\documentclass[10pt]{book}
\usepackage{appendix}
\usepackage{endnotes}
\usepackage[all]{xy}
\usepackage{subfigure}
\usepackage{physics}
\usepackage{amsmath}
\usepackage{amsfonts}
\usepackage{amssymb}
\usepackage{amscd}
\usepackage{amsthm}
\usepackage{latexsym}
\usepackage{amsbsy}
\usepackage{float}
\usepackage[german,english]{babel}
\usepackage{mathrsfs}
\usepackage{url} 
\usepackage{perpage}
\MakePerPage{footnote}
\renewcommand{\thefootnote}{\ifnum\value{footnote}>9 \arabic{footnote}\else\fnsymbol{footnote}\fi}
\DeclareMathOperator{\arccosh}{arccosh}
\usepackage[pdftex]{graphicx}
\usepackage[usenames]{color}
\definecolor{Dblue}{rgb}{0,0,1}
\definecolor{purple}{rgb}{1.0,0.0,0.16}
\definecolor{green}{rgb}{0,1,0}
\definecolor{red}{rgb}{1,0,0}
\definecolor{blue}{rgb}{0.57,0.0,0.97}
\definecolor{gray}{rgb}{1,1,.98}
\definecolor{white}{rgb}{1,1,1}
\definecolor{black}{rgb}{0,0,0}
\definecolor{purp}{rgb}{0.74,0.42,0.96}
\definecolor{rang}{rgb}{0.73,0.00,0.00}{}
\usepackage[most]{tcolorbox}
\usepackage{colortbl}
\usepackage{slashed}
\newtheorem{lemma}{Lemma}[]

\newtheorem*{theorem*}{Theorem}

\newtheorem*{definition*}{Definition}

\newtheorem*{example*}{Example}

\newtheorem*{remark*}{Remark}

\newcommand{\id}{{\rm Id}}
\newcommand{\C}{\mathbb{C}}

\newcommand{\del}{\partial}

\newcommand{\cA}{\mathcal{A}}
\newcommand{\cH}{\mathcal{H}}
\newcommand{\R}{\mathbb{R}}
\usepackage{color}
\usepackage{float}
\usepackage{hyperref}
\hypersetup{
    colorlinks=true,
    linkcolor=black,
    urlcolor=black,
    linktoc=all
}
\usepackage{tcolorbox}

\definecolor{propergray}{gray}{0.5}  % Define a proper gray

\newtcolorbox{graybox}{
  colback=propergray!20,
  colframe=propergray!80,
  arc=2mm,
  boxrule=0.5pt,
  left=6pt, right=6pt, top=6pt, bottom=6pt
}
\def\A{{\mathbb A}}
\def\B{{\mathbb B}}
\def\C{{\mathbb C}}
\def\F{{\mathbb F}}
\def\K{{\mathbb K}}

\def\N{{\mathbb N}}
\def\P{{\mathbb P}}
\def\Q{{\mathbb Q}}
\def\R{{\mathbb R}}
\def\Z{{\mathbb Z}}
\def\H{{\mathbb H}}
\def\Ad{{\rm Ad}}
\def\Aut{{\rm Aut}}

\def\Tr{{\rm Tr}}
\def\tr{{\rm tr}}

\def\cA{{\mathcal A}}
\def\cB{{\mathcal B}}

\def\cE{{\mathcal E}}
\def\Jac{\operatorname{Jac}}

\def\cH{{\mathcal H}}

\def\cF{{\mathcal F}}

\def\cK{{\mathcal K}}
\def\cL{{\mathcal L}}

\def\cO{{\mathcal O}}

\def\cR{{\mathcal R}}
\def\cS{{\mathcal S}}
\def\End{{\rm End}}
\def\Spec{{\rm Spec}}

\def\cW{{\mathcal W}}

\def\spzb{\overline{\Spec \Z}}
\newcommand{\ie}{{\it i.e.\/}\ }

\def\qqq{\,,\quad \forall}

\def\pert{{\rm Pert}}
\def\Pic{\operatorname{Pic}}
\usepackage{appendix}
\usepackage[all]{xy}
\usepackage{subfigure}
\usepackage{physics}
\usepackage{amsmath}
\usepackage{amsfonts}
\usepackage{amssymb}
\usepackage{amscd}
\usepackage{amsthm}
\usepackage{latexsym}
\usepackage{amsbsy}
\usepackage[german,english]{babel}
\usepackage[pdftex]{graphicx}
\usepackage[usenames]{color}
\definecolor{Dblue}{rgb}{0,0,1}
\definecolor{purple}{rgb}{1.0,0.0,0.16}
\definecolor{green}{rgb}{0,1,0}
\definecolor{red}{rgb}{1,0,0}
\definecolor{blue}{rgb}{0.57,0.0,0.97}
\definecolor{gray}{rgb}{1,1,.98}
\definecolor{white}{rgb}{1,1,1}
\definecolor{black}{rgb}{0,0,0}
\definecolor{purp}{rgb}{0.74,0.42,0.96}
\definecolor{rang}{rgb}{0.73,0.00,0.00}{}
\usepackage[most]{tcolorbox}
\usepackage{colortbl}
\def\qqq{\,,\quad \forall}
\usepackage{color}
\usepackage{hyperref}
\hypersetup{
    colorlinks=true,
    linkcolor=black,
    urlcolor=black,
    linktoc=all
}
\begin{document}

\begin{titlepage}
\title{\Huge{\bf Spectral Frontiers}\\
 \vskip 1cm
 \Large{Geometry, Quantum Physics and Number Theory}\\

\vskip 1cm Alain Connes and Masoud Khalkhali}
\author{ }
\date{ }
\maketitle
\end{titlepage}
% the cover, on the back of the title page
\thispagestyle{empty}
\definecolor{covercharcoal}{HTML}{1B1B1F}
\null
\begin{tikzpicture}[remember picture,overlay]
\fill[covercharcoal] (current page.south west) rectangle (current page.north east);
\node[inner sep=0pt] at (current page.center) {\includegraphics[height=\paperheight]{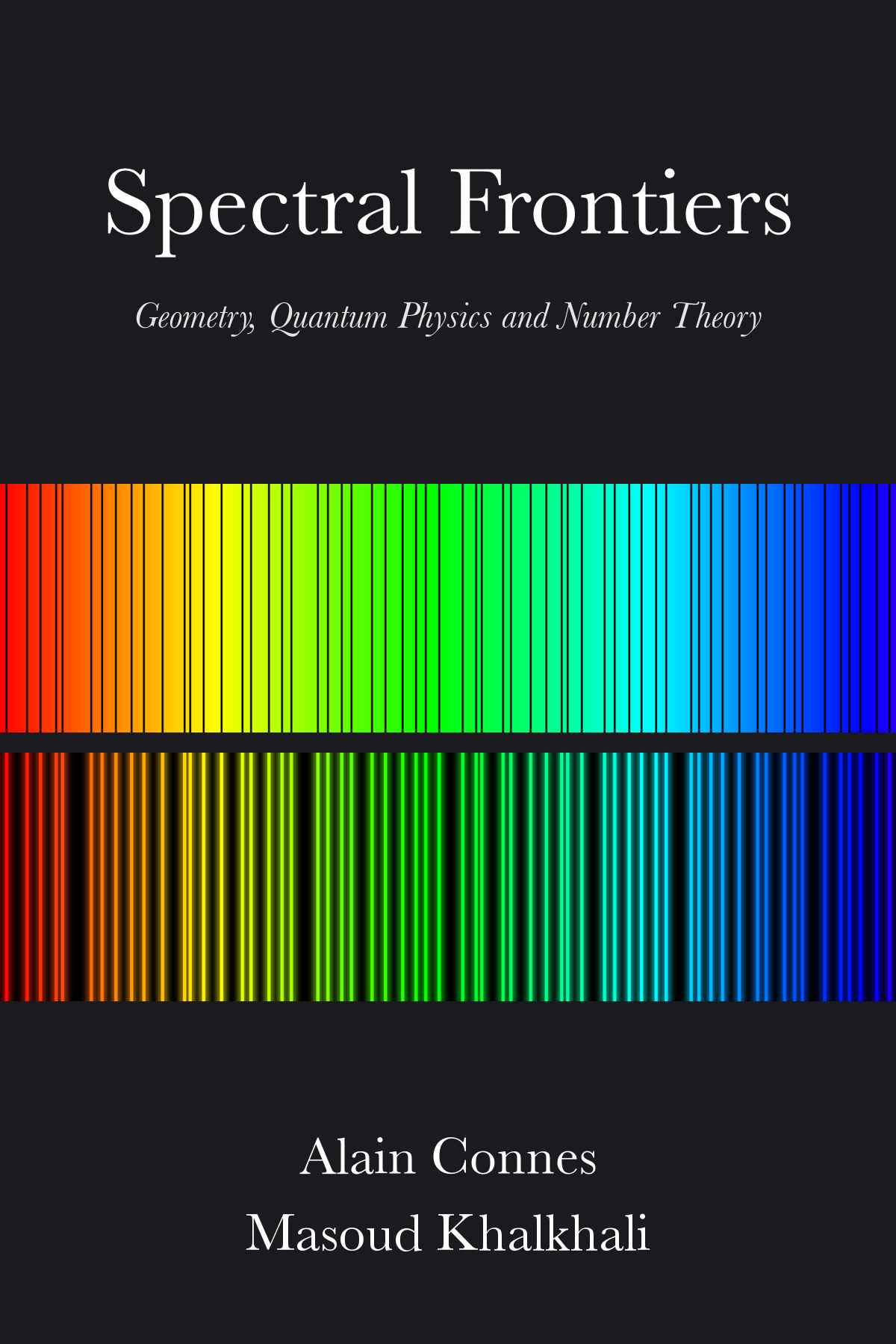}};
\end{tikzpicture}
\newpage
\chapter*{Abstract}
This book is an introduction to the spectral point of view that links noncommutative geometry, quantum physics and number theory. It is written about a century after Heisenberg's discovery of matrix mechanics in June 1925.

\medskip

The first chapters introduce the mathematical language through examples such as Morley's theorem, then the duality between geometric intuition and algebraic reasoning, and Galois's theory of ambiguity, with several recent developments illustrating the fertility of Galois's ideas.

\medskip

We then follow the evolution of the concept of space from Riemann's inaugural lecture, and the role of spectra in physics, from Newton's prism to the dark lines of Fraunhofer and the formulas of Balmer and Rydberg. The birth of quantum theory, with Planck, Bose, Einstein, Heisenberg and Dirac, leads to the Dirac operator, a square root of the Laplacian, and to spectral geometry, which studies the relation between the shape of a space and its spectrum.

\medskip

Two chapters are devoted to von Neumann and the theory of factors, where time emerges from noncommutativity, and to the history of entropy from Carnot to von Neumann. We show that the natural language of classical thermodynamics is a semifield of characteristic one.

\medskip

In the chapter on the zeros of the Riemann zeta function, these zeros appear as an absorption spectrum for the scaling action on a noncommutative space associated with the prime numbers. Using the Dirichlet principle, familiar to Riemann, and a general result on the reality of all zeros of the Fourier transforms of ground states, we obtain from a few terms of the Euler product a remarkably accurate approximation of the first zeros of zeta. For instance, the $53$ primes less than $250$ give the first thousand zeros, each with an accuracy of at least $10^{-500}$. The explanation involves the semilocal Weil quadratic form, which has a finite dimensional sector of minuscule eigenvalues governed by the time-frequency uncertainty operator of signal theory.

\medskip

The last chapters present noncommutative spaces, such as leaf spaces of foliations and noncommutative tori, and three of the tools used to analyse them: cyclic cohomology, the Baum-Connes assembly map and the quantized calculus. They culminate in the notion of spectral shape, in which the line element is replaced by the propagator of fermions, the inverse of a Dirac operator, and distances are measured by waves instead of geodesics. Applied to the fine structure of spacetime, this paradigm expresses the action principle for gravity coupled with the Standard Model through spectral invariants.

\medskip

\noindent{\bf On the use of artificial intelligence.} This book is the fruit of seven years of work, during which it was written without any use of artificial intelligence. In its final stage, AI assistants were used to proofread the text carefully and to improve its formulation in places. Every change was examined and approved by the authors, who remain solely responsible for the content. Some illustrations, described in their captions as artistic renderings or imagined pictures, were made with ChatGPT; they are not historical documents.

\tableofcontents

\chapter{Introduction}
\label{Intro}
 The birth of noncommutative geometry  can be traced back to a night in June 1925, about a century before this book was written,  when around three in the morning Werner Heisenberg, while working alone on the island of Heligoland
in the North Sea,  discovered  what would soon  be known as   matrix mechanics and the noncommutativity of the phase space of microscopic mechanical systems. This discovery, together with Heisenberg's uncertainty principle, showed in a stunning manner that the formulation of physics in classical terms, using commuting coordinates on classical phase space,  does not work in the quantum world and that the Planck constant $h$ is a signpost of noncommutativity that is ignored at the classical level. After  Heisenberg's discovery,  Born and Jordan in their 1925 paper put Heisenberg's  new quantum  mechanics on a firm mathematical basis;  in particular,  they observed that Heisenberg's   doubly indexed quantum observables are matrices and
his multiplication rule  is in fact  matrix multiplication. Born and Jordan showed that if one wants to ensure energy conservation in Heisenberg's theory  it is necessary and  sufficient to quantize observables following a certain ordering rule. Energy conservation, incidentally, was what Heisenberg had checked around three in the morning in Heligoland. 

\medskip 
 Most importantly,  John von Neumann then reformulated quantum mechanics using Hilbert space operators, showing the equivalence with the Schr\"odinger approach and providing  tools of tremendous power from mathematics to develop quantum mechanics with great success. He went much further, while working  at the Institute for Advanced Study in Princeton in the 1930s, with his assistant  Francis Murray in identifying {\it subsystems} of a quantum system as {\it factorizations} of the underlying Hilbert space.  This led to the creation of {\it rings of operators}, now called {\it von Neumann algebras}, as a field of study within the general theory of operators on  Hilbert space, which is of fundamental importance in both quantum physics and pure mathematics. 

\medskip
 The symmetries of Hilbert space are encoded by unitary operators and they abound because of the uniqueness of the infinite-dimensional Hilbert space  with countable basis. Rings of operators (\ie von Neumann algebras) consist of operators respecting a given family of symmetries. 
 In other words they are defined as the commutants of subgroups of the group of unitary operators.  The simplest example is the algebra 
of all bounded operators on a Hilbert space, or the direct sum of such algebras.  In  the finite-dimensional case there are no others.  An  early result in the theory is that a commutative von Neumann algebra is just the algebra  of all bounded measurable functions on a measure space, modulo equality almost everywhere, under pointwise multiplication.   It  is exactly for this reason that the theory of von Neumann algebras is usually  regarded as noncommutative measure theory.  Their relevance    owes much to an unexpected  result   by Murray and von Neumann, dealing with 
the original question  asked by von Neumann, which  was:
$$\text{\it What   is a  subsystem of a quantum system?}$$
 At the level  of Hilbert spaces, to have a subsystem, the simplest guess is to have  a `factorization' of the Hilbert space.
The physically meaningful quantities are the observables and one is led to   investigate the meaning of such a factorization at the level of operator algebras.
A {\it factor}  is an algebra of operators which has all the obvious properties of the algebra of operators which act only in one of the two terms of a factorization of the Hilbert space.  It turns out that a factor has a very simple and natural internal characterization. In fact a von Neumann algebra is defined to be a  factor if its center consists of scalar multiples of the identity operator. 
Von Neumann's original guess was that, as in the finite-dimensional case, all factors would  be algebraically isomorphic to the algebra of operators in some Hilbert space.  Murray and von Neumann set out to prove this. 
 But, to their surprise,  what they discovered was that there is indeed a zoo of factors  that are hidden  behind the curtain and they started to lift the curtain. It took them seven years of intensive work with at least four major long papers to arrive at the first step of the classification of factors. 
\begin{center}
\begin{figure}[H]
\begin{centering}
\includegraphics[width=0.95\textwidth]{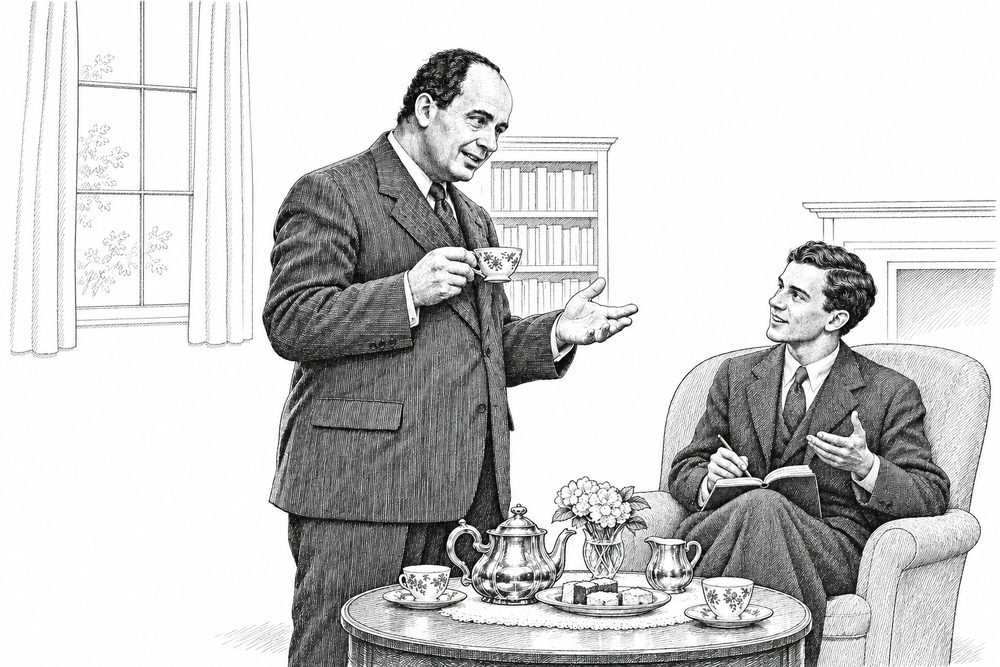}
\caption{An artistic rendering of von Neumann and Francis Murray at tea in Princeton.\label{vnprinceton}}
\end{centering}
\end{figure}
\end{center}
They discovered unexpected factors  which did not correspond to tensor product decompositions  and developed the theory of factors, which they classified into three types.

\begin{itemize}
\item {\bf  Type I:}
The ring is isomorphic to the algebra of operators in a Hilbert space.

\item 
{\bf  Type II:} The ring  is not of type I but admits a trace.

 \item {\bf  Type III:}  All that remains.

\end{itemize}

%\newpage
  
 Until the beginning of the 1970s the type III factors remained largely mysterious, in spite of the examples of Powers and the work of Araki and Woods.   
     In his  1972 PhD thesis\footnote{One of us (Alain Connes) has devoted himself doggedly to the problems addressed in this volume. Consequently, we find ourselves citing several of his own results. We hope the reader will excuse the ‘self-advertising’ character of these citations.}   Alain Connes  showed that factors $\mathcal{M}$ admit a canonical time evolution, \ie a canonical homomorphism 
$$
\R \stackrel{\delta}{\longrightarrow} {\rm Out}(\mathcal{M})=\Aut(\mathcal{M})/{\rm Int}(\mathcal{M})
$$
by showing that the class of the modular automorphism  in the quotient of the group of automorphisms by the ``inner" ones  does not depend on the choice of the faithful normal state to which the Tomita-Takesaki theory   associates  a one-parameter group of automorphisms. This uniqueness of the class of the modular automorphism   drastically changed the status of the two invariants which Connes  had previously introduced,   by making them computable. In particular the group of {\em periods} of the factor is the subgroup formed of the times for which $\delta(t)$ is the identity, and many non-trivial non-closed subgroups appear in this way. The fundamental invariant of factors is the {\em modular spectrum}   of Connes, which gave the subdivision of type III into 
 type  III$_\lambda$, $\lambda\in [0,1]$.  He then showed   moreover that the classification of factors of type  III$_\lambda$, $\lambda\in [0,1)$,  is reduced to that of type II rings of operators and their automorphisms. A factor of type III$_\lambda$, $\lambda\in (0,1)$, is uniquely obtained from a factor of type II  and an automorphism which  scales the trace by the factor $\lambda$.
In the III$_0$ case, the associated type II ring has a non-trivial center  and, using the restriction of the automorphism to the center, one obtains a very rich invariant, a flow, later called the flow of weights, which Connes used, together with the work of Wolfgang Krieger in ergodic theory, to show the existence of hyperfinite non-ITPFI\footnote{Infinite tensor product of finite type I factors.} factors.  
 For the general structure theory, only the case III$_1$ remained open in Connes's thesis; this case   was later resolved   by Takesaki.

\medskip  

 At this  point one could fear that the theory of factors would remain foreign to  mainstream mathematics. This is not the case, thanks to the  construction (in 1976) of the von Neumann algebra  canonically associated to a foliated manifold. Ergodicity shows that there exist in general very few scalar-valued functions on the space of leaves of a foliation, and the basic idea of quantum mechanics of replacing scalar-valued functions by operator-valued ones remedies this defect. The von Neumann algebra of a foliated manifold is formed of random operators, \ie of  families of operators parameterized by leaves and acting in the Hilbert space  of square-integrable half-densities on the leaf. Modulo equality almost everywhere one gets a von Neumann algebra for the algebraic operations given by pointwise addition and multiplication.
 The  geometric examples lead  naturally to the most exotic factors, the prototype being the Anosov foliation of the sphere bundle of 
 Riemann surfaces\footnote{Compact with constant negative curvature.}, whose von Neumann algebra is the hyperfinite factor of type III$_1$.
 
\medskip

The above construction of the von Neumann algebra of  a foliation only captures the `measure theory' of the space of leaves. But such spaces inherit a much richer structure from the topological and differential geometric structure of the ambient manifold. This fact served as a fundamental motivation for the development of noncommutative geometry.

\medskip 
  What the theory of von Neumann algebras has revealed is that their  underlying `spaces' are dynamical, in that they generate their own time evolution, in sharp contrast with ordinary spaces, which are static. It is crucial to emphasize that noncommutative geometry isn't merely a generalization of classical geometry. While it encompasses familiar spaces as special cases, its perspective is distinct, influenced by quantum mechanics rather than its classical counterpart. This vantage point introduces intriguing surprises.  To emphasize again,  noncommutative spaces have an intrinsic   temporal evolution which arises from their measure theory, endowing them with thermodynamic attributes and the arrow of time. 
 It is this new feature that
makes the new theory exciting and not just a deformation of ordinary geometry.
As a consequence noncommutative spaces have a thermal behavior and
one can study what happens under thermal changes. 
The main tool in this endeavor originates from the link between the Heisenberg time evolution, which acts on observable quantities,  and a thermal equilibrium state at a fixed absolute temperature. The parameter $\beta$ which appears in the formulation of this link (the KMS condition described below) is the inverse temperature multiplied by the constant $\hbar/k_B$ where $k_B$ is the Boltzmann constant and $\hbar =\frac{h}{2 \pi}$ is the reduced   Planck constant. The Planck constant relates energy to frequency (as in $E=h \nu$), while the Boltzmann constant relates energy to temperature, as seen in various equations of statistical mechanics and thermodynamics. It follows\endnote{The Boltzmann constant has dimension $[M][L]^2[T]^{-2}[K]^{-1}$ and the Planck constant has dimension $[M][L]^2[T]^{-1}$ so the ratio  $\hbar/k_BT$ has the dimension of time with numerical value, up to a factor of $2\pi$, of the order of $1.638 \times 10^{-13}\,\mathrm{s}$ at room temperature.} that   $\beta$  has the same physical dimension as time.

\medskip

The relation between the time evolution  and a thermal state  was mathematically formulated at the end of the 1960s  by three theoretical physicists, Rudolf Haag, Nicolaas Hugenholtz and Marinus Winnink. They gave it the names of three physicist predecessors: Ryogo Kubo, who introduced the condition in 1957, and Paul C. Martin and Julian Schwinger, who used it in 1959 to define thermodynamic Green's functions. The detailed mathematical formulation of this KMS condition  does not concern us at this point and a heuristic formulation will suffice.  It is the equality 
which allows one to switch the order of the product of two observables  at the price of letting one of them evolve until the imaginary time $t=i\beta$. This condition follows from the cyclicity of the trace in the type I situation. The Tomita-Takesaki result is that for a normal faithful state on a von Neumann algebra  there exists a unique
one-parameter group of automorphisms 
which fulfills the  KMS condition for $\beta=1$, time being measured in units of $\beta$. 

\medskip 

As explained above, the point of departure of the classification of factors is   that the class of this group modulo inner automorphisms is independent of the choice of the normal faithful state. With these tools one can investigate the thermodynamics of noncommutative spaces as follows. One fixes the topology of the space by specifying the algebra of continuous functions. The measure theory provides a state on this algebra and a corresponding von Neumann algebra, and one assumes that the modular automorphism group  globally preserves the algebra defining the topology. One then determines the states   which fulfill the KMS condition at various inverse temperatures.

\medskip

By a general result these states form a simplex and its elements are uniquely described as barycenters of probability measures carried by the set  of extreme points of the simplex. In the commutative case nothing happens when one changes the temperature and the extreme points form the compact spectrum of the algebra. In the noncommutative case the typical scenario is that of spontaneous symmetry breaking.  The original state  is of type  III and reflects the non-trivial noncommutative space  underlying the algebra. When one cools down the space, the uniqueness of the KMS$_\beta$ state no longer holds and the set of extreme points gives a classical shadow of the noncommutative space. The transition from a unique equilibrium state to non-uniqueness when one lowers the temperature is typical of phase transitions in physics. A symmetry group  of the system fixes the unique KMS state at the critical temperature and acts in general non-trivially on the set  of 
KMS$_\beta$ states at lower temperature (\ie larger $\beta$). This is the phenomenon of spontaneous symmetry breaking. 
One has a compact group  of automorphisms of the algebra of observables which commutes with the time evolution.

\medskip 
This compact group  acts on the compact convex space of $\mathrm{KMS}_\beta$ states, and hence on its extreme points. The non-triviality of this action  means that extreme equilibrium states have a smaller symmetry group than the original group of symmetries, thus illustrating spontaneous symmetry breaking.\endnote{
 To illustrate this concept, consider the classic case of a ferromagnet. Above the critical temperature, $T_c$, which is around $10^3 \mathrm{~K}$ for iron, disorder reigns supreme, and the individual magnetic moments are randomly oriented. However, when the temperature falls below $T_c$, these moments begin to align, leading to a state of order. In a three-dimensional context, this results in a variety of thermodynamically homogeneous phases, each corresponding to a different point of  the two-dimensional sphere representing all possible directions in three-dimensional space. 
The  group of rotations in three-dimensional space  governs the symmetries of the system. At high temperatures $\left(T>T_c\right)$, the equilibrium state of the system is  invariant under this rotational symmetry. Yet, in the low-temperature regime ($T<T_c$), this symmetry is spontaneously broken. The group of rotations in three-space now acts in a non-trivial manner on the array of thermodynamic phases, while the choice of a specific equilibrium state leads  to a symmetry-breaking phenomenon.}

\medskip

Tools coming from operator algebras allow one to handle the measure theory and the topology of noncommutative spaces.  The richness of the  geometry of leaf spaces  shows that one needs to expand the classical tools of differential geometry so that they make sense for noncommutative spaces. 
The  figure in the epilogue of  this book  gives an overall picture of how the refined properties of leaf spaces and more general noncommutative spaces are treated in noncommutative geometry.  One of the striking new features is how measure theory interacts with a priori foreign features such as the secondary characteristic classes of foliations. Cyclic cohomology plays a central role in noncommutative geometry as the replacement of de Rham theory. One of its early striking applications, using as a key tool the time derivative of the cyclic cocycle which is the transverse fundamental class, is that the flow of weights, when the Godbillon-Vey invariant of the foliation is non-vanishing, admits an invariant probability measure.  This implies immediately that the von Neumann algebra has a non-trivial type III component, and exhibits the deep interplay between characteristic classes and ergodic theory of foliations.

\medskip

In the nascent stages of noncommutative geometry, there was little reason to anticipate its relevance to the two quintessential spaces of mathematical and physical inquiry: the fabric of spacetime and the enigmatic set of prime numbers. This field, developing with abstract frameworks and theoretical constructs, seemed distant from the concrete  realities of these fundamental spaces. The initial focus of noncommutative geometry was primarily on exploring new mathematical landscapes, rather than applying these concepts to existing ones. However, as the discipline evolved, a series of unexpected and profound connections emerged. First, the reformulation of the gauge theories in the new metric paradigm applied to a two-sided space generated the Higgs field of particle physics in an unexpected geometric manner. Second, the thermodynamics of a specific quantum statistical mechanical system produced a noncommutative space intimately related to primes and the zeros of the Riemann zeta function. Remarkably, the abstract tools and principles of noncommutative geometry began to offer insightful perspectives on the very nature of spacetime and shed light on the intricate structure of prime numbers. These developments came as a surprise, transforming the perception of noncommutative geometry from a purely abstract mathematical field to one with deep and direct implications for understanding the fundamental aspects of our universe and the mathematical fabric underlying it. The unforeseen applicability of noncommutative geometry to spacetime and the set of primes not only enriched our comprehension of these spaces but also underscored the unpredictable and interconnected nature of mathematical discovery.

 \begin{center}
\begin{figure}[H]
\begin{centering}
\includegraphics[width=0.95\textwidth]{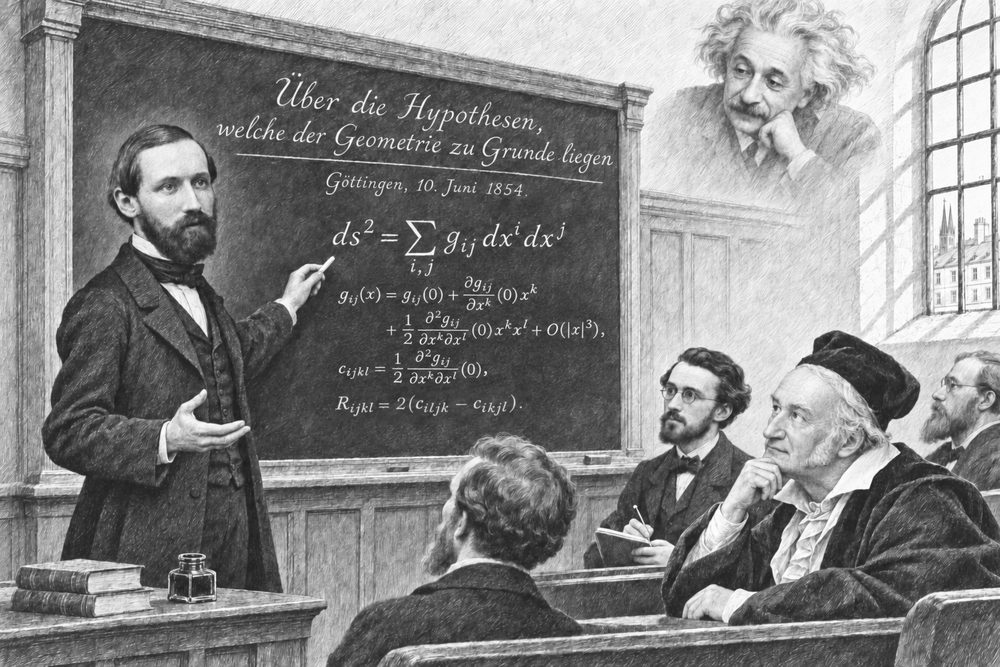}
\caption{An artistic reconstruction of Bernhard Riemann's Habilitation Lecture, ``On the Hypotheses Which Lie at the Foundations of Geometry,'' delivered in G\"{o}ttingen on 10 June 1854. Gauss, who attended the lecture, listens attentively; the young Richard Dedekind is included as Riemann's friend and future editor. Riemann's ideas on metrics and curvature opened the way to geometry in arbitrary dimensions. Einstein's imagined presence above evokes the profound influence of this new geometry on his general theory of relativity. The formula on the blackboard holds in normal coordinates.}
\end{centering}
\end{figure}
\end{center}

\section{Spacetime and noncommutative geometry}
\label{STandNCG}

 The concept of spacetime presents formidable puzzles to physicists and mathematicians. From Euclid to Gauss, Bolyai, Lobachevsky, and Riemann, the study of geometry has always been driven by the quest to discern the most fitting geometry capable of reflecting the intrinsic properties of physical space. This encompasses the space in which we dwell and which is accessible to our sensory perceptions. Among these mathematicians, Euclid emerges as particularly successful in aligning geometry with the real  world.
Euclid's choice of definitions and axioms for his two- and three-dimensional geometries set a precedent that resonated remarkably well with our physical reality. His parallel postulate, which states that only one line can be drawn through a point that is parallel to a given line, seemed to encapsulate the behavior of lines and planes in our everyday experiences. This congruence of Euclidean geometry with our sensory observations was a significant triumph and allowed for the creation of a framework that proved indispensable in fields ranging from classical physics  to architecture and  engineering.

\medskip 

However, as the  exploration of the forces of nature  became  deeper and our understanding expanded, it became evident that the nature of space itself was far more intricate than Euclid's geometry could encapsulate. On the mathematical side, revolutionary insights led to the discovery of non-Euclidean geometries in the 19th century.  Figures like Gauss, Bolyai, Lobachevsky, and Riemann dared to question the validity of Euclid's parallel postulate and explored alternative possibilities. Their daring intellectual pursuits led to  geometries that were different from the familiar Euclidean framework.
 Bolyai and Lobachevsky boldly examined the consequences of discarding Euclid's parallel axiom and developed a non-Euclidean geometry, which operates within a space where infinitely many parallels to a given line pass through a point outside it. Gauss, on the other hand, contemplated the curvature of surfaces and introduced the concepts  of {\it  intrinsic curvature} and {\it intrinsic geometry}, which paved the way for Riemann.  Riemann's revolutionary contributions extended the Gaussian curvature  notion to higher dimensions and  developed the tools to study curved spaces, ultimately leading to the development of the mathematical framework underpinning Einstein's theory of general relativity.

Einstein's formulation of the general theory of relativity, based on Riemann's work on differential geometry,  provided a framework for understanding spacetime's classical dynamics. It  unifies gravity and spacetime curvature, which  is a testament to the power of these alternative geometric perspectives. The very fabric of spacetime is understood to be curved by the presence of massive objects, fundamentally altering the trajectories of objects moving within it.
However, insights from quantum mechanics have shown  the limitations of this classical geometric description, revealing the need for a more nuanced foundation.

\medskip 

  Before explaining     why noncommutative geometry is relevant in the study of  spacetime, let us quote 
Alexandre Grothendieck (1928--2014) on the subject of space and spacetime in particular.  Without any doubt, the problem of space was at the center  of Grothendieck's mathematical creativity.    As we shall see later,   Grothendieck's thinking, and in particular his approach to the problem of space, was mainly informed by internal needs of mathematics and a desire to solve problems of mathematics like the celebrated Weil conjectures in the most natural way. So the following passage by him,  where he talks about the problem of space as informed by the needs of physics, is indeed a rare instance.   In the prelude to  his mathematical autobiography  {\it R\' ecoltes et Semailles}\footnote{Harvests and Sowings.},   Grothendieck makes the following points on the search for relevant geometric models for physics and  on Riemann's Habilitation Lecture on the foundations of geometry:

 \begin{quote}
\noindent {\it ``Fifteen or twenty years ago, leafing  through the modest volume constituting Riemann's complete works, I had been struck by a remark of his “in passing”.
He observes that it could well be that the ultimate structure of space is ``discrete'', and that the ``continuous'' representations we make of it perhaps constitute a simplification (perhaps excessive, in the long run...) of a more complex reality; that for the human mind, ``the continuous" was easier to grasp than ``the discontinuous", and that it therefore serves us as an ``approximation" to apprehend the discontinuous.
This is a remark of surprising penetration in the mouth of a mathematician, at a time when the Euclidean model of physical space had never before been called into question. In the strictly logical sense, it is rather the discontinuous which, traditionally, has served as a technical method of approach to the continuous.
Developments in mathematics over the past few decades have shown a much more intimate symbiosis between continuous and discontinuous structures than was previously imagined in the first half of this century. Still, to find a “satisfactory” model (or, if necessary, a set of such models, “connecting” as well as possible...), be it ``continuous'',  ``discrete'' or of a ``mixed'' nature -- such work will undoubtedly involve great conceptual imagination, and a keen flair for apprehending and bringing to light mathematical structures of a new type.
This kind of imagination or ``flair'' seems rare to me, not only among physicists (where Einstein and Schr\" odinger seem to have been among the rare exceptions), but even among mathematicians (and here I speak fully informed).
To sum up, I predict that the expected renewal (if it has yet to come...) will come rather from a mathematician at heart, well informed of the great problems of physics, than from a physicist. But above all, it will take a man with ``philosophical openness" to grasp the crux of the problem. This is by no means of a technical nature, but a fundamental problem of ``philosophy of nature''.''}\endnote{Original French: 
   ``Il doit y avoir d\'ej\`a quinze ou vingt ans, en feuilletant le modeste volume constituant l'\oe uvre compl\`ete
 de Riemann, j'avais \'et\'e frapp\'e par une remarque de lui ``en passant''. Il y fait observer qu'il se pourrait
 bien que la structure ultime de l'espace soit ``discr\`ete'', et que les repr\'esentations ``continues'' que nous
 nous en faisons constituent peut-\^etre une simplification (excessive peut-\^etre, \`a la longue$\ldots$) d'une r\'ealit\'e plus complexe~; que pour l'esprit humain, ``le continu'' \'etait plus ais\'e \`a saisir que ``le discontinu'', et qu'il nous sert, par suite, comme une ``approximation'' pour appr\'ehender le discontinu.

 C'est l\`a une remarque d'une p\'en\'etration surprenante dans la bouche d'un math\'ematicien, \`a un moment o\`u le mod\`ele euclidien de l'espace physique n'avait jamais encore \'et\'e mis en cause~; au sens strictement logique, c'est plut\^ot le discontinu qui, traditionnellement, a servi comme mode d'approche technique vers le continu.

Les d\'eveloppements en math\'ematique des derni\`eres d\'ecennies ont d'ailleurs montr\'e une symbiose bien plus intime entre structures continues et discontinues, qu'on ne l'imaginait encore dans la premi\`ere moiti\'e de ce si\`ecle. Toujours est-il que de trouver un mod\`ele ``satisfaisant'' (ou, au besoin, un ensemble de tels mod\`eles, se ``raccordant'' de fa\c{c}on aussi satisfaisante que possible$\ldots$), que celui-ci soit ``continu'', ``discret'' ou de nature ``mixte'' -- un tel travail mettra en jeu s\^urement une grande imagination conceptuelle, et un flair consomm\'e pour appr\'ehender et mettre \`a jour des structures math\'ematiques de type nouveau.

 Ce genre d'imagination ou de ``flair'' me semble chose rare, non seulement parmi les physiciens (o\`u Einstein et Schr\"odinger semblent avoir \'et\'e parmi les rares exceptions), mais m\^eme parmi les math\'ematiciens (et l\`a je parle en pleine connaissance de cause).

Pour r\'esumer, je pr\'evois que le renouvellement attendu (s'il doit encore venir$\ldots$) viendra plut\^ot d'un math\'ematicien dans l'\^ame, bien inform\'e des grands probl\`emes de la physique, que d'un physicien. Mais surtout, il y faudra un homme ayant ``l'ouverture philosophique'' pour saisir le n\oe ud du probl\`eme. Celui-ci n'est nullement de nature technique, mais bien un probl\`eme fondamental de ``philosophie de la nature''.''}
\end{quote}

  \begin{center}
\begin{figure}[H]
\begin{centering}
\includegraphics[width=187bp]{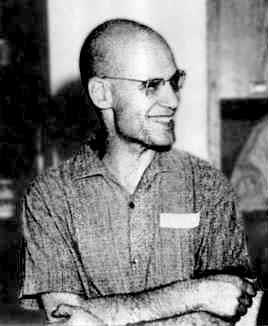}
\caption{Alexandre Grothendieck in 1970. Photo: Konrad Jacobs, Oberwolfach Photo Collection, CC BY-SA 2.0 de.}
\end{centering}
\end{figure}
\end{center}

As we shall see later in this book, for Riemann, the concept of a {\it discrete nature of space}  represented a logical possibility that warranted careful evaluation rather than outright dismissal. This was the kind of open-mindedness and imagination that Grothendieck found in Riemann and said is so rare among practitioners of physics and mathematics. Riemann  emphasized that experimental facts should serve as the ultimate arbiter in this matter, underscoring the importance of scrutinizing physical reality at short distances. The statement that experimental facts are the ultimate judge in deciding the true geometry of space is not surprising in itself, as it has always been the case, but Riemann's  insistence on short distances and what happens there is quite new and remarkable.  In his own words in his Habilitation Lecture: 
 
 \begin{quote}\noindent {\it``Either therefore the reality which underlies space must form a discrete manifoldness, or we must seek the ground of its metric relations outside it, in binding forces which act upon it."}\endnote{Original German: ``Es muss also entweder das dem Raume zu Grunde liegende Wirkliche eine discrete Mannigfaltigkeit bilden, oder der Grund der Massverhältnisse ausserhalb, in darauf wirkenden bindenden Kräften, gesucht werden.''}
 \end{quote}

It is worth noting that Riemann,  writing in the mid-19th century,  had no inkling of the advent of quantum mechanics and the peculiar phenomena that manifest  themselves only at very small distances. These  phenomena   can often be even more enigmatic than the concept of discreteness of space  itself. As we shall indicate next,  quantum mechanics and  especially  forces  that act only at microscopic distances  reveal the noncommutative fine texture of spacetime.

       \medskip 
 
 The fundamental importance of noncommutative geometry in comprehending the spatiotemporal framework of physics  emerges most straightforwardly from its critical involvement with the non-abelian gauge theories intrinsic to the Standard Model of particles and forces. These gauge theories elevate the symmetry group of gravity, \ie the diffeomorphism group of spacetime, into a larger assembly, an amalgam achieved through a semi-direct product with the group of gauge transformations of the second kind. The core of the Kaluza-Klein concept is centered on trying to  interpret this expanded group as the diffeomorphism  group of a manifold existing in higher dimensions, but passing to higher dimensions  produces groups which do not have the above amalgam structure (the connected component of the identity of the diffeomorphism group of a compact connected manifold is a simple group). Noncommutative geometry provides an alternate avenue which resolves this issue. Specifically, the diffeomorphism group of a space  corresponds to the automorphism group of the involutive algebra (an algebra with an adjoint operation $f\mapsto f^*$, here complex conjugation) of smooth functions on that space. Replacing this algebra with the Morita equivalent noncommutative algebra of  $n$ by $n$ matrices over it precisely augments the algebra's automorphism group in the manner required by the non-abelian gauge theory featuring the gauge group equal to the special unitary group, up to its center. This extension from Riemannian geometry to noncommutative spaces occurs within an operator-based and spectral framework. 

\medskip

The essence of a geometric space is captured by its coordinate algebra  and its metric-defining ``line element''.  Introducing the novel paradigm of spectral shape elaborated later in this book accomplishes the fusion of discrete and continuous aspects within a shared stage, namely, operators in Hilbert space, where the discrete and continuous coexist at the price of non-commuting. The line element is given by the fermion propagator, and the Yukawa coupling matrix  of the Standard Model furnishes the contribution of  the finite geometry to the inverse of this propagator,  revealing the fine structure of spacetime, as discerned by the known particles and forces. Historically, the constitution of the finite geometry was gradually revealed using the bottom-up approach, following a journey inward in our grasp of matter and forces, as anticipated by Newton:

{\em
\begin{quote}
``The Attractions of 	Gravity, Magnetism and Electricity,  reach to very sensible distances, and so have been observed by vulgar Eyes, and there may be others which reach to so small distances as hitherto escape Observation."\footnote{Newton, {\it Opticks}, Query 31.}
\end{quote}}

The adjustment of  the finite geometry to particles and forces occurred  through an incremental approach, eventually harmonizing with phenomena like the Higgs mechanism and the seesaw mechanism through geometric interpretation. Nonetheless, a conclusive end to this pursuit remained elusive, and the rationale for the presence of the noncommutative finite structure was nebulous. As we shall see in Section \ref{emerging},  this scenario was transformed drastically by the joint quantization of the fundamental class in both $K$-homology and $K$-theory. The Dirac operator, \ie the inverse of the fermion propagator, embodies the $K$-homology fundamental class, while rendering the $K$-theory fundamental class necessitates employing the Feynman slash of the coordinates, unveiling the slight noncommutativity intrinsic to the finite algebra  derived from Clifford algebras. A seemingly purely geometric puzzle ultimately gave rise to the very same finite algebra  $M_2(\H)\oplus M_4(\C)$ as the classification of finite geometries, in which the algebra of the Standard Model, found bottom-up, is contained.

\medskip

A notable  feature of the noncommutative  geometry approach  is its economy of encoding. This economy mirrors the significance of letter order in written language. In addition to the finite algebra, the coordinate algebra is extended by introducing a `punctuation symbol' whose fourth power is equal to one. The ensuing noncommutativity transgresses the confines of finite-dimensional algebraic frameworks, and provides the transition into the continuum. This arrangement permits the formulation of higher-order analogues of commutation relations, thereby quantizing volume and encapsulating all four-dimensional spin geometries. 

\medskip 
Besides giving a deep reason for the slight amount of noncommutativity inherent to spacetime as witnessed in non-abelian gauge theories, noncommutative geometry also provides a conceptual understanding of the action functional 
which governs the forces of nature. It  expresses the very elaborate Lagrangian given by gravity coupled with the Standard Model, with all its subtleties such as the Brout-Englert-Higgs mechanism which gives masses to the W and Z bosons and, through the Yukawa couplings, to the fermions, the seesaw mechanism which explains the small neutrino masses, etc.,  as pure gravity on a geometric spacetime whose texture is slightly more elaborate than the 4-dimensional continuum.  This refinement is a perfect illustration of the prophecy of Riemann that the foundation of the metric relations lies in binding forces which act upon space. 
All the computations are performed in Euclidean signature.   The action functional is given by the spectral action, which depends a priori upon the choice of a test function, but this choice only plays a minor role. A specific choice related to the Riemann zeta function allows one to interpret the spectral action   as the entropy of matter and we shall  give a  detailed description of this fact in Chapter~\ref{SpectralShapes}. 

\medskip

\section{Primes and noncommutative geometry}\label{primesncg}

When faced with a particularly challenging problem, mathematicians often employ a counterintuitive yet effective strategy: they first broaden the scope of the problem, embracing a more general context. This approach allows for the exploration of wider patterns, relationships, and principles that might not be apparent in the narrower original setting. Once these broader insights are gained, the mathematician then strategically proceeds by analogy, adapting these newly discovered concepts to the original, more specific problem. This process of generalization followed by specialization not only provides a unique vantage point but also often reveals solutions that are otherwise obscured in the complexity of the specific problem.

\medskip 

In the particular case of the Riemann hypothesis, to be abbreviated as RH in this book,  this strategy leads us to consider, in place of the Riemann zeta function (whose history will be amply described  later in Chapter \ref{RH}), a simpler function associated not to the prime numbers but to the prime ideals of rings of the same nature as the ring of integers. More precisely, this leads to a generalization of the Riemann hypothesis to function  fields over finite fields. In March 1940, 
 the French mathematician  Andr\'{e} Weil (1906--1998), in a letter to his sister, the philosopher, mystic, and  activist Simone Weil (1909--1943),  described the analogy, one of the deepest in mathematics, which motivated his quest  to prove the Riemann hypothesis for function  fields over finite fields.  
Weil starts his letter by commenting on the role of analogy in the development of mathematics  and then focuses  on number theory:

  \begin{quotation}
\noindent {\it ``With all of this, we have made great progress;
but it is not enough. The purely algebraic theory
of algebraic functions in any arbitrary field of constants is not rich enough so that one might draw
useful lessons from it. The `classical' theory (that
is, Riemannian) of algebraic functions over the
field of constants of the complex numbers is infinitely richer; but on the one hand it is too much
so, and in the mass of facts some real analogies become lost; and above all, it is too far from the theory of numbers. One would be totally obstructed
if there were not a bridge between the two.

\medskip

And just as God defeats the devil: this bridge exists; it is the theory of the field of algebraic functions over a finite field of constants (that is to say,
a finite number of elements: also said to be a Galois field, or earlier `Galois imaginaries'  because
Galois first defined them and studied them; they
are the algebraic extensions of a field with $p$ elements formed by the numbers $0, 1, 2, \dots ,p-1,$
where one calculates with them modulo $p$, $p =$
prime number). They appear already in Dedekind.
A young student in G\"{o}ttingen, killed in 1914 or
1915, studied, in his dissertation that appeared in
1919 (work done entirely on his own, says his
teacher Landau), zeta functions for certain of these
fields, and showed that the ordinary methods of
the theory of algebraic numbers applied to them.
Artin, in 1921 or 1922, took up the question again,
again from the point of view of the zeta function;
F. K. Schmidt made the bridge between these results and those of Dedekind-Weber, in the process
of providing a definition of the zeta function that
was birationally invariant. In the last few years,
these fields were a favourite subject of Hasse and
his school; Hasse made a number of beautiful contributions.
$\cdots \cdots \cdots$
my  work consists in deciphering a trilingual
text; of each of the three
columns I have only disparate fragments; I have
some ideas about each of the three languages: but
I know as well there are great differences in meaning
from one column to another, for which nothing
has prepared me in advance.''}\endnote{The letter is included in Weil's Collected Papers (\OE uvres Scientifiques), Volume I, published by Springer in 1979, pages 244–255. An English translation by Martin H. Krieger was published in the Notices of the American Mathematical Society, Volume 52, Number 3, in March 2005. André Weil,  having a disagreement
with the French authorities on the subject
of  his military `obligations’,  spent February through May of
1940  in a military prison. He wrote this letter to his sister Simone in March 1940 while in prison. When he was
released, he went into the service.}\\
--- From a letter of Andr\'{e} Weil to Simone Weil. 
\end{quotation}
\begin{center}
\begin{figure}[H]
\begin{centering}
\includegraphics[scale=0.4]{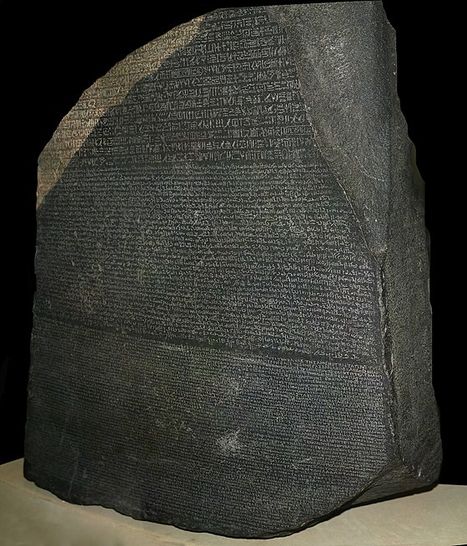}\\
\caption{The Rosetta Stone on display
in the British Museum, London.}
\end{centering}
\end{figure}
\end{center}

  \begin{center}
\begin{figure}[H]
\begin{centering}
\includegraphics[width=0.95\textwidth]{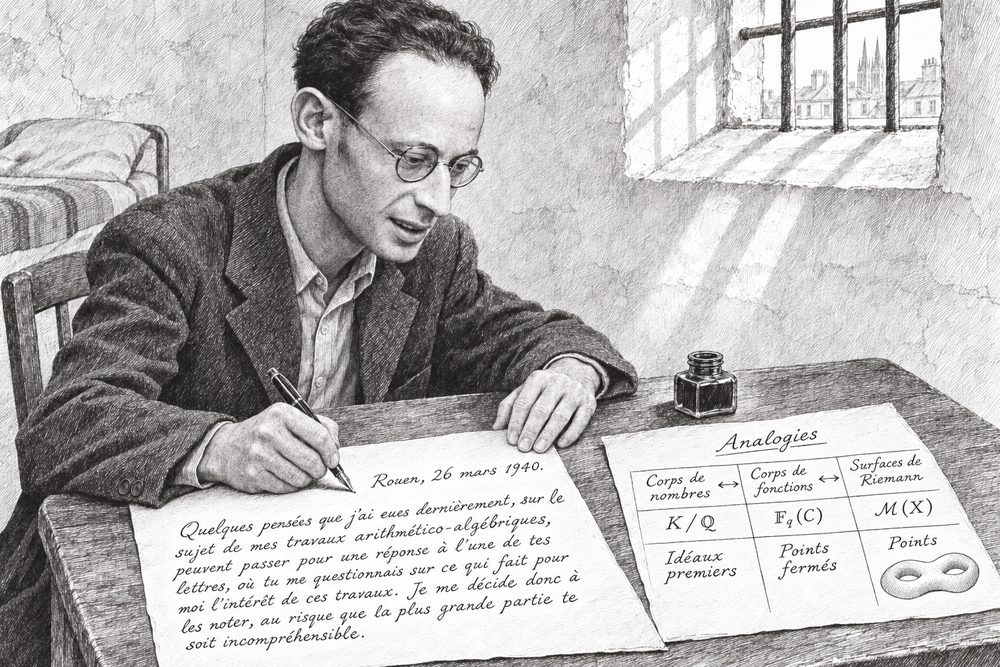}
\caption{An artistic rendering of Andr\'{e} Weil (1906--1998) writing to his sister Simone from the prison of Rouen, March 1940.}
\end{centering}
\end{figure}
\end{center}

The  original Rosetta Stone is an ancient Egyptian artifact inscribed with a decree in three scripts: hieroglyphs, Demotic, and Greek. Discovered in 1799, it was crucial for deciphering Egyptian hieroglyphs, as the Greek text provided a linguistic key to understanding the long-lost writing system. Its importance lies in bridging modern scholarship with ancient Egyptian civilization, unlocking vast historical, cultural, and linguistic insights. The three mathematical theories  which appear in Weil's  comparison with the three texts of the Rosetta Stone are  
\begin{enumerate}
\item Algebraic number fields.
\item Function fields over finite fields.
\item Riemann's theory of algebraic functions over  the complex numbers.
\end{enumerate}
 The last one is infinitely richer, and plays a role similar to that of the Greek text. The middle one became more accessible using the third one as a guide, and it played a key role in developing algebraic geometry to replace the transcendental methods of Riemann's  theory. The role of the first text, \ie of the Egyptian hieroglyphs, is played by algebraic number fields, and the Riemann hypothesis allows us to measure our lack of understanding of this text. The function field--number field  analogy, \ie the relation between the first text and the other two,   has a history that goes back to the 19th century and the work of Dedekind-Weber  on the theory of algebraic functions in one 
variable\endnote{The foundational paper by Richard Dedekind and Heinrich Weber is titled ``Theorie der algebraischen Functionen einer Veränderlichen" (Theory of Algebraic Functions of One Variable), published in 1882 in the Journal für die reine und angewandte Mathematik (Crelle's Journal), Volume 92, pages 181–290. 
This seminal work established a rigorous algebraic foundation for the theory of algebraic functions of a single variable, drawing analogies between number fields and function fields. It played a crucial role in the development of modern algebraic geometry and arithmetic geometry.
John Stillwell translated this paper, enriching it with historical context and commentary. The translation is available as ``Theory of Algebraic Functions of One Variable'', published by the American Mathematical Society and the London Mathematical Society in 2012.},  as well as  Kronecker's 
work\endnote{In his paper ``Grundzüge einer arithmetischen Theorie der algebraischen Größen" (Foundations of an Arithmetic Theory of Algebraic Quantities, 1882), Kronecker introduced his arithmetic theory of algebraic quantities. He developed a framework for understanding algebraic structures that included both number fields and function fields.}, 
 and Hermite's work on the theory of elliptic functions.   Weil went on to prove the Riemann hypothesis for curves over finite fields along the lines he sketched in his letter to his sister Simone. To do this he had to work out a new foundation for algebraic geometry over fields of  arbitrary characteristic and the notion of space, that is, abstract algebraic varieties,  in that context. This he did in his groundbreaking book  {\it Foundations of Algebraic Geometry} in 1946.

\medskip

The setting proposed by Weil in his book  turned out not to be powerful enough. The most modern notion of space in algebraic geometry, called a {\it scheme}, was finally put forward by Alexandre  Grothendieck in the 1950s.
   This notion of {\it scheme}   provides another key for the trilingual text of the Rosetta Stone. It shows that the three spaces appearing in the three texts are regular schemes of dimension one. We shall elaborate on that later in the book, but for now, 
to whet your appetite,  and at the risk of getting a bit ahead of ourselves, let us mention that the American  mathematicians David Mumford and Barry Mazur suggested around 1963  that the spectrum Spec $\Z$ of the ring $\Z$ of integers, when endowed with its \'{e}tale topology, should be seen as a 3-dimensional manifold! This is based on calculations in the so-called \'{e}tale cohomology of the ring $\Z$.   Moreover,  the maps $\Z \to \F_p $ define for each prime $p$ a subset of Spec $\Z$ that, in this new geometry,  looks like a knotted circle, and the circles of different primes are linked in a non-trivial way! 

\medskip

In the middle text, \ie the theory of curves $C$ over finite fields, the analogue of the Riemann zeta function appears as a generating function for the counting function $N(q^n):=\#C(q^n)$ which counts the number of points of the curve over the finite field $\F_{q^n}$ with $q^n$ elements, the extension of degree $n$ of the field of constants $\F_q$. By interpreting $C(q^n)$ as fixed points of the $n$-th power of the Frobenius automorphism acting on the points of $C$ over an algebraic closure of $\F_q$, which generates  the Galois group of the extension, Weil was able to exploit the full power of the geometric analogy between the last two texts.

\begin{center}
\begin{figure}[H]
\begin{centering}
\includegraphics[scale=0.6]{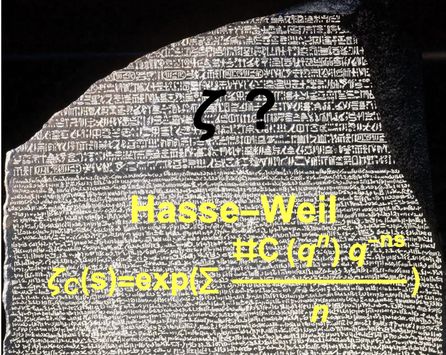}
\caption{The  Hasse-Weil interpretation of the Riemann zeta function for function fields.\label{Rosetta1}}
\end{centering}
\end{figure}
\end{center}

In the first text, \ie the theory of algebraic number fields and the Riemann hypothesis, one seeks a geometric framework  which would in particular provide an analogue of the Frobenius and of the Hasse-Weil formula. This analogue should give the completed Riemann zeta function $\zeta_\Q(s):=\pi^{-s/2}\Gamma(s/2)\zeta(s)$ in terms of the action of the Frobenius on a suitable space. The above  \'{e}tale  site for  Spec $\Z$ is quite far from such a goal. 

\medskip

We shall now explain how  noncommutative geometry provides an answer to this quest, where the Frobenius is replaced by a one-parameter group of automorphisms, more precisely an action of the scaling group $\R_+^*$ on a space $X_\Q$.  The adele class space, of which $X_\Q$ is a quotient, was first discovered as a noncommutative space, \ie as a space of the same nature as the space of leaves of a foliation, and its noncommutative algebra of functions appeared before the geometric interpretation of the space in adelic terms. 

\medskip

In fact, for several years an analogy had been known between the role of the modular spectrum $S(\mathcal M)$  in the classification of factors and the role of the module in class field theory. The module is a canonical morphism defined on the idele class group whose range is a closed subgroup  of the group of positive real numbers under multiplication. In  that analogy,  the one-parameter group of automorphisms of the type II$_\infty$ factor associated to a factor of type III$_1$ is the analogue of the Frobenius in the class field theory setup. But for a long time this was just an analogy without a precise content. As we discussed above, foliations give rise to factors and the example of the Anosov foliation of the sphere bundle of a Riemann surface of genus $>1$ gives a factor of type III$_1$, where the associated type II$_\infty$ factor and flow are given by the action of the geodesic flow on the horocycle foliation. This is interesting but it corresponds\footnote{According to the paper of Victor Guillemin: Lectures on spectral theory of elliptic operators. Duke Math. J. 44 (1977), no. 3, 485--517.} to the {\it Selberg trace formula}, which we now briefly describe.
In the 1950s, the Norwegian mathematician Atle  Selberg made a groundbreaking discovery known as the Selberg trace formula. This formula establishes a profound connection between the lengths of closed geodesics on a hyperbolic surface and the spectrum of the Laplace operator on that surface. Furthermore, Selberg introduced a zeta function derived from the lengths of geodesics and proved an analogue of the Riemann hypothesis for this zeta function, up to finitely many real zeros. This achievement allowed him to obtain precise estimates for the lengths of closed geodesics.
Remarkably, this mathematical journey reveals an intriguing analogy. If we replace the lengths of geodesics with $\log p$, for   prime numbers $p$, and the spectrum of the Laplacian with the zeros of the Riemann zeta function, we find ourselves in the realm of the Riemann hypothesis itself.
The crucial difference, however, is that the contributions of the lengths of periodic orbits in the Selberg trace formula appear with the opposite sign to the contribution of primes in the explicit formulas. 

\medskip 

We  now describe the key example at the origin of the link between noncommutative geometry and number theory.
This example came not from foliations but from discrete groups. Discrete groups give rise, when they are far from abelian, to the noncommutative space which plays the role of their dual. It manifests itself through its topology, embodied in the convolution algebra, and its measure theory, embodied in the regular representation. In most interesting cases one gets in this way a factor of type II$_1$, and the thermodynamics is not relevant. In order to obtain type III situations one needs to consider pairs formed by a discrete group and a subgroup which is {\it almost normal}\endnote{Given a discrete group $\Gamma$, a subgroup $\Gamma_0\subset \Gamma$ is almost normal when the orbits of $\Gamma_0$ acting on the left on $\Gamma / \Gamma_0$ are finite.}. The constructions of the convolution algebra and of the regular representation extend to
“almost normal pairs” and now give rise  to type III examples.

\medskip 
The interplay between primes and noncommutative geometry came from a specific almost normal pair associated to the field $\Q$ of rational numbers. The discrete group is the group of affine transformations\footnote{The semi-direct product of the additive group of $\Q$ by the multiplicative group of positive rational numbers.}  of $\Q$. The almost normal subgroup is the group of integer translations\footnote{The  subgroup $\Z$ of the additive group of $\Q$.}. To this almost normal pair corresponds its Hecke algebra, which, at  the measure theory level,  gives the hyperfinite factor of type III$_1$.  The system thus obtained, with its natural one-parameter group of automorphisms, is the BC-system\footnote{After J.-B.~Bost and A. Connes.}. 
The cooling of the system, as explained above,  gives a phase transition
with spontaneous symmetry breaking, where the symmetry is the Galois 
group of the cyclotomic extension of $\Q$ and the values of the extreme
states give the class field theory isomorphism. But the main point is that
the partition function of the system is the Riemann zeta function $\zeta(\beta)$. 

\medskip

In August 1996, Connes was invited to the conference “In Celebration of the Centenary of the Prime Number Theorem, A Symposium on the Riemann Hypothesis,” held from August 12 to 15 at the University of Washington in Seattle. There, he presented a lecture on his joint work with Bost. After his talk, Selberg remarked, “It is unclear at this point that there will be any link between what you have done and the zeros of the Riemann zeta function.” This observation was, of course, correct in the sense that the mere appearance of the Riemann zeta function as a partition function does not, in itself, imply that its zeros play a fundamental role.
Upon returning from the conference, Connes experienced a week of idle reflection before making a key realization: the decomposition of the type III BC-system as a type II crossed product with $\mathbb{R}_+^*$ naturally gives rise to a noncommutative space (corresponding to the type II part) and a scaling flow. What he discovered\footnote{Inspired  by the above-mentioned paper of Guillemin on the Selberg trace formula.} is that the action of the scaling flow on the adele class space\endnote{
The {\it adele class space}, introduced by Alain Connes, provides a geometric and analytic framework for studying global structures in number theory using the tools of  noncommutative geometry. It is particularly significant in exploring connections between number theory and quantum mechanics, and in studying the Riemann hypothesis.
The adele class space is a noncommutative space associated with a global field $K$ (typically $K = \mathbb{Q}$, the rational numbers). It is constructed using the {\it ring of adeles} $\mathbb{A}_K$ and its quotient by the {\it multiplicative group of the field} $K^\times$. Formally, the adele class space is:
\[
K^\times\backslash \mathbb{A}_K,
\]
where $\mathbb{A}_K$ is the adele ring of $K$, and $K^\times$ is the multiplicative group of $K$.
The adele ring $\mathbb{A}_K$ is defined as the restricted product of the completions of $K$ at all its places (archimedean and non-archimedean):
   \[
   \mathbb{A}_K = \prod_v' K_v,
   \]
   where $K_v$ is the completion of $K$ at place $v$, and the restricted product condition ensures $x_v \in \mathcal{O}_v$ (the ring of integers at $v$) for almost all $v$. For $K = \mathbb{Q}$, the adele ring is:
   \[
   \mathbb{A}_{\mathbb{Q}} = \mathbb{R} \times \prod_{p \text{ prime}}' \mathbb{Q}_p.
   \]
 The idele group consists of the invertible elements of the adele ring:
   \[
    {\rm GL}_1(\mathbb{A}_K)= \{ x \in \mathbb{A}_K : x_v \neq 0 \text{ for all } v\  \&\  (x_v^{-1})_v \in  \mathbb{A}_K\}.
   \]
   The idele class group is the quotient of the idele group by the multiplicative group of the field embedded diagonally:
    \[
    K^\times\backslash {\rm GL}_1(\mathbb{A}_K).
       \]
The adele class space $K^\times\backslash \mathbb{A}_K$ is the quotient of $\mathbb{A}_K$ by $K^\times$, embedded diagonally.} gives the geometric explanation of the terms that André Weil had identified as contributing to the explicit formulas when abelian $L$-functions are taken all together. This provided a strikingly simple way to account for the contributions of the various places of the field of rational numbers using the
adele class space, which is the quotient  of the adeles of $\Q$ by the non-zero rational numbers acting by multiplication.  Further investigation  of this space revealed that not only the explicit formulas of Riemann-Weil but also  the spectral realization of the zeros of $L$-functions appeared naturally from the noncommutative  geometry of the adele class space, as will be discussed in Chapter \ref{RH}.  At the conference in Seattle, Michael Berry and Jonathan Keating had been pointing out  a wrong sign when one tries to make the semiclassical analogy of the Riemann zeta function with  the Selberg zeta function. And so the fact that the spectral realization of zeros of $L$-functions appeared as an absorption spectrum was a great revelation because it cured this problem of sign! When, in 1996, Connes sent his paper to Enrico Bombieri, he got a long and thoughtful answer in an email dated December 5th, 1996. Bombieri had himself tried, some twenty years earlier, to explain the explicit formula as a trace, and had been stopped by the very sign that the absorption spectrum now accounted for:
\begin{quote}
{\it I think you found the right (or almost right) setup for explaining the explicit formula as a trace. I tried for a while around 1974 to do that, but I could not account for the $-$ sign. It was clear that, in analogy with what happens in the function field case with the theory of correspondences, where one had to factor out the trivial correspondences, one had to work with some kind of quotient, but I could not find it. Moreover, your explanation of how the $\log p$ terms arise from primitive periodic orbits is certainly the right one. So I view all this as a major step forward in finding the right setting for solving RH.}
\end{quote}
He also questioned the weight that Connes had introduced in the measure defining his Hilbert space. He warned of the following risk:
\begin{quote}
{\it the consequence will be fixing Weil's explicit formula at the expense of losing the a priori unitarity of the spectrum. In this case, RH will become the tautology that RH is true if and only if the spectrum is unitary.}
\end{quote}
Connes's first results\endnote{This was in 1996. Connes continued working on the details of his approach. In March 1997, he was invited to give a talk at the Institute for Advanced Study in Princeton, where he presented his ideas. His construction used an auxiliary Sobolev norm to realize the zeros on the critical line. Bombieri had already questioned the naturalness of the weight in his December 1996 email. An unusual and revealing incident occurred shortly afterward, which has been recounted in Marcus du Sautoy's book on prime numbers.

\medskip

The episode took place in April 1997, sixteen months before the International Congress of Mathematicians (ICM) in Berlin. On April 1st, Enrico Bombieri answered an April Fool's message from Doron Zeilberger with one of his own. There had been ``fantastic developments'' since Connes's lecture at the Institute the previous Wednesday, he wrote: a young physicist in the audience had seen ``in a flash that one could set the whole thing in a combinatorial setting using supersymmetric fermionic-bosonic systems'' and, ``using the C-based meta-language MISPAR, after six days of uninterrupted work'', had obtained ``the required positivity of Weil's explicit formula'', and with it the Riemann hypothesis. The email closed with regards from Paula Cohen and the request ``Please give this the highest diffusion.'' (We quote the copy kept on Doron Zeilberger's web site.)

\medskip

What followed was a rather amusing chain of events. Forwarded from one mailbox to the next, the message reached many mathematicians days after April 1st, out of the context of April Fool's Day, and some of them took it at face value. On April 7th it even went out to all those preregistered for the Berlin congress, in a circular letter of the congress signed by the President of its Organizing Committee and entitled ``Riemann conjecture solved?'', as news which, if correct, ``deserves wide distribution''. An addendum sent the same day reported that the message was ``(most likely) an April Fool's joke, though a good one, based indeed on significant new work by Alain Connes''.

\medskip

In December 1997 the congress announced its plenary speakers, chosen in early summer 1997 by the Program Committee of the International Mathematical Union. The congress's circular letters and its official report do not establish that the April episode influenced the choice of speakers. Among the plenary speakers was Christopher Deninger, who since 1991 had been developing a conjectural cohomological formalism in which zeta and $L$-functions appear as regularized determinants and the explicit formulas of number theory take the form of Lefschetz trace formulas (C.~Deninger, \textit{Lefschetz trace formulas and explicit formulas in analytic number theory}, J. Reine Angew. Math. 441 (1993), 1--15); Connes's note of 1996 and his papers of 1997 and 1998 cite his work on regularized determinants. The text of Deninger's lecture, given on August 26, 1998, appeared in the volume of plenary lectures, which was completed after the congress and was available electronically by November 11, 1998 (C.~Deninger, \textit{Some analogies between number theory and dynamical systems on foliated spaces}, Documenta Math., Extra Volume ICM 1998, vol.~I, 163--186). This text compares the explicit formulas with trace formulas for flows on foliated spaces, drawing, as Connes had, on Guillemin's work on distributional trace formulas. It mentions Connes once, in its introduction: ``There is also a very interesting recent approach by Connes [C] to the Riemann conjecture for Hecke $L$-series which bears some formal similarities to the preceding considerations. It seems to be closer in spirit to the theory of automorphic $L$-functions though.'' Here [C] is the note of 1996, which had proposed the space of adele classes as a good candidate for Deninger's arithmetic site. The text does not cite the longer accounts that Connes had given in 1997: the 28-page text published, under the title of the later Selecta paper, in the proceedings of the 1997 \textit{Journées Équations aux dérivées partielles} (article no.~4), and the lecture he gave on November 23, 1997, at the Current Developments in Mathematics meeting organized by Harvard and MIT in Cambridge, Massachusetts, published as \textit{Trace formula on the adèle class space and Weil positivity} (Current Developments in Mathematics 1997, International Press, 1999, 5--64). The long paper that followed, \textit{Trace formula in noncommutative geometry and the zeros of the Riemann zeta function}, whose results Connes announced in September 1998 at a conference on the Riemann hypothesis at the Erwin Schrödinger Institute in Vienna, appeared as a preprint of the IHES (IHES/M/98/72, October 1998) and of the Schrödinger Institute (ESI 620, 1998), was posted on the arXiv on November 10, 1998, and was published in Selecta Math. (N.S.) 5 (1999), 29--106.

\medskip

There is a further difference. In Connes's approach, the space underlying the trace formula had been identified in the 1996 note: the space of adele classes, the quotient of the adeles by the multiplicative group of the field, on which the idele class group acts. Deninger's framework posited a space yet to be found: his Berlin text speaks of ``the searched for dynamical systems'' and of a space ``whatever its nature'', and expects it, if its flow is complete, to take a form ``reminiscent of the idèlic picture''. The text develops the comparison through leafwise cohomology and does not discuss noncommutative geometry.

\medskip

The point that matters is a simple one. In Connes's approach, the space underlying the proposed trace formula exists, and it was identified in 1996 as the space of adele classes. What remained to do was not to find this space but to analyze it and understand its structure, so as to prove on it the trace formula, which the 1996 note had not rigorously justified and whose validity would imply the Riemann hypothesis. Chapter~\ref{RH} describes how far this has gone.} were published in 1996 in a Comptes Rendus note\footnote{Formule de trace en géométrie non-commutative et hypothèse de Riemann. C. R. Acad. Sci. Paris Sér. I Math. 323 (1996), no. 12, 1231--1236.}.

\medskip

To appreciate the adele class space 
$\mathbb{Q}^\times\backslash \mathbb{A}_{\mathbb{Q}}$, it is best to view it as the maximal abelian cover of the space $X_\Q$  obtained  by dividing the adele class space by the maximal compact subgroup  of the idele class group, which is the Galois group of the cyclotomic extension of $\Q$ and the symmetry group of the BC-system.   The space $X_\Q$ admits a simple description in terms of rank-one groups. It is the union of the space of such groups up to isomorphism with the space of rank-one subgroups of $\R$. The role of the maximal abelian cover of $X_\Q$ is played by the  quotient map  $\mathbb{Q}^\times\backslash \mathbb{A}_{\mathbb{Q}}\to X_\Q$. 

\medskip

One has for each prime $p$ the subset $C_p$ of $X_\Q$ formed by those  rank-one subgroups of $\R$ which are isomorphic to the additive group of rational numbers whose denominator is a power of $p$.  The space $C_p$ is a circle of length $\log p$ globally preserved under the action of the scaling group $\R_+^*$ on $X_\Q$.
These periodic orbits supply the key contributions to the Riemann-Weil explicit formula specialized to the $L$-function given by the Riemann zeta function. This noncommutative space $X_\Q$ then
gives the analogue of the Hasse-Weil formula (which only existed in the 
function field case) for the Riemann zeta function  (completed with its archimedean local factor) as well, thus transposing the formula from one language (that of function fields) to the most mysterious one. 

\medskip
\begin{center}
\begin{figure}[H]
\begin{centering}
\includegraphics[scale=0.5]{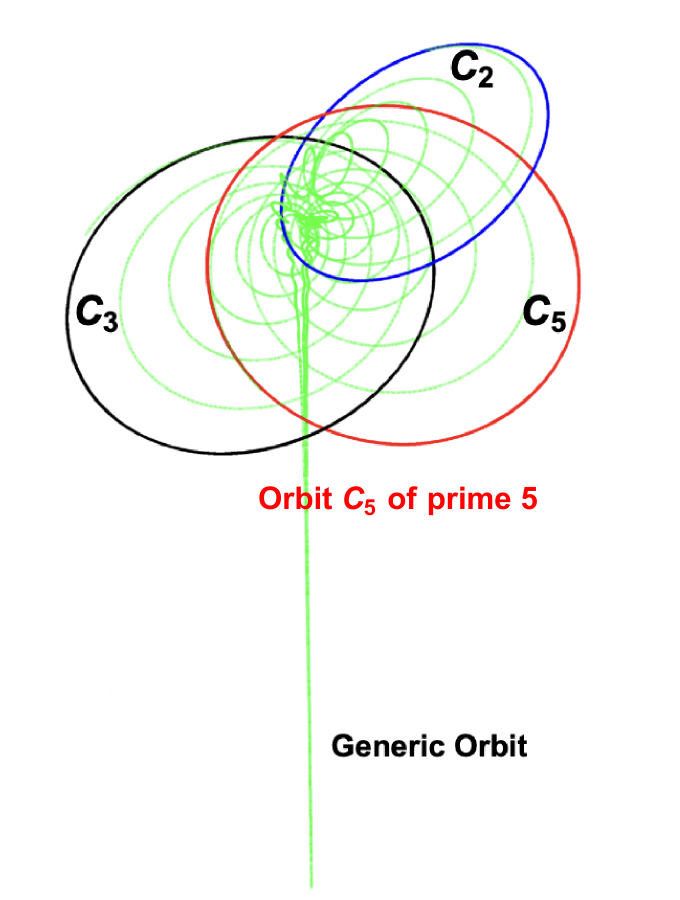}
\caption{The periodic orbits $C_p$ for $p=2,3,5$ and the dense generic orbit.\label{perorbit}}
\end{centering}
\end{figure}
\end{center}

\medskip

It turns out that the  covering map $\pi: \mathbb{Q}^\times\backslash \mathbb{A}_{\mathbb{Q}}\to X_\Q$ from the adele class space  gives a geometric realization of the analogy between knots and primes. 

\begin{center}
\begin{figure}[H]
\begin{centering}
\includegraphics[scale=0.6]{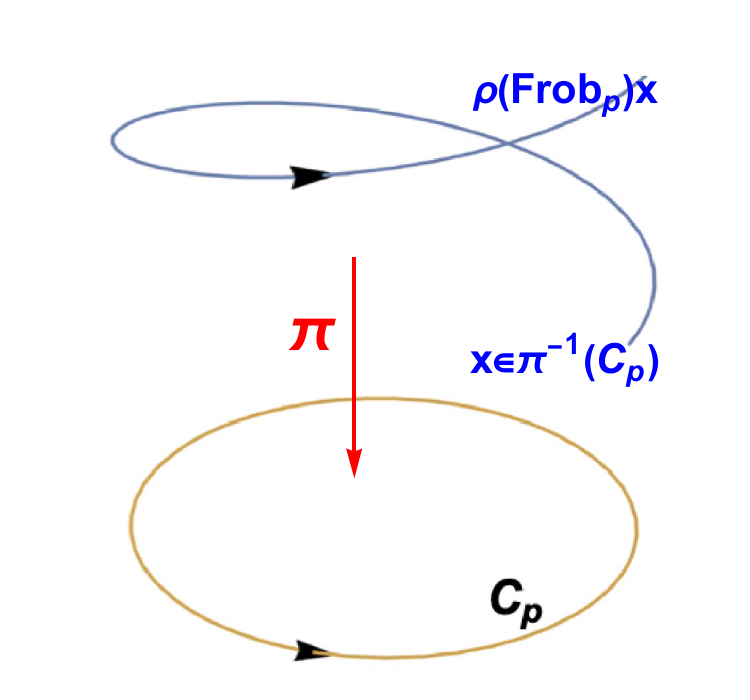}
\caption{The monodromy of the orbit $C_p$ in the covering $\pi$.\label{monodrom}}
\end{centering}
\end{figure}
\end{center}
More precisely, in the Mumford-Mazur  analogy, using  the Grothendieck  \'{e}tale  topology of $\Spec\,\Z$, the entanglement between a prime $p$ and all other primes is described by  first removing all  primes $p'\neq p$ from $\Spec\,\Z$---one gets in this way $\Spec\,\Z_{(p)}$, the spectrum of the localized ring  $\Z_{(p)}$---and then trying to lift the ``circle'' $\Spec(\F_p)$ associated to $p$ to the maximal abelian cover of  $\Spec\,\Z_{(p)}$. The obstruction to lifting  is given by the image $\rho({\rm Frob}_p)$  of the Frobenius generator  under the canonical map $\rho$ from the  \'{e}tale  fundamental group of the finite field $\F_p$ to  the abelianized \'etale fundamental group of $\Spec\,\Z_{(p)}$. The key result then\footnote{A. Connes, C. Consani, Knots, Primes and the adele class space. arXiv:2401.08401.} is that  the monodromy, obtained when one tries to lift the periodic orbit $C_p\subset X_\Q$ of length $\log p$ in the covering $\mathbb{Q}^\times\backslash \mathbb{A}_{\mathbb{Q}}$, is exactly the element  $\rho({\rm Frob}_p)$  of  the abelianized \'etale fundamental group of $\Spec\,\Z_{(p)}$, a group which appears as the automorphism group of the fiber $\pi^{-1}(C_p)$. This fact considerably
reinforces the suitability of the space  $X_\Q$ for the geometry underlying RH.

\medskip

  We shall explain in Section \ref{sectjac} of Chapter \ref{RH} that the geometry of $X_\Q$ is precisely that of the \emph{arithmetic Picard monoid} $\Pic(\spzb)$ of the arithmetic  curve $\spzb$. The monoid law which replaces the group law of the Picard group is the product induced on $X_\Q$  by the product of  adeles. 

Unlike the classical Picard group, which classifies invertible sheaves, the monoid $X_\Q$ classifies \emph{metrized line bundles}: torsion-free rank-one abelian groups $L$ endowed with a semi-norm on $L\otimes_\Z\R$. The moduli space $\Pic(\spzb)$ of these geometric objects is canonically isomorphic to $X_\Q$ and the monoid law is given by the tensor product. 
In this picture, the union $\mathcal X_\Q$ of the periodic orbits $C_p$ (representing the finite primes), the archimedean orbit $C_\infty$ and the generic orbit $\R_+^*$ is identified as the pullback of the covering $X_\Q \to X_\Q/\R_+^*$ under the \emph{universal Abel-Jacobi map}
\[
\Theta: \spzb \longrightarrow \Jac(\spzb) \cong X_\Q/\R_+^*.
\]
This embedding realizes $\spzb$ as a subset of its Jacobian, $\Jac(\spzb):= \Pic(\spzb)/\R_+^*$, providing the geometric support for the covering of $\spzb$ obtained as the  pullback 
\[
\xymatrix{
\mathcal{X}_\Q \ar[r] \ar[d] & X_\Q \ar@{->>}[d] \\
\spzb \ar[r]^{\Theta} & \Jac(\spzb)
}.
\]
This geometric framework responds to the quest expressed by Enrico Bombieri in 1996 at the end of his email message, from which we quoted above. Bombieri remarked that the essential difficulty, specifically the positivity in Weil's formula, pointed toward the necessity of a Jacobian analogue for infinite genus:
\begin{quote}
{\it ``To prove positivity, we need something like the Jacobian, and it is here that things get tough, I suspect that we need something like $A^{\infty} / S(\infty)$ where $S(\infty)$ plays the role of an infinite symmetric group. After all, the Jacobian is almost $C^{g} / S(g)$, and in our case we must have $g=\infty$... Maybe your non-commutative geometry ideas will play an essential role in finding this.''}
\end{quote}
As Connes and Consani demonstrate\footnote{A. Connes, C. Consani, \emph{On the Jacobian of $\spzb$}, arXiv:2602.15941.}, the adelic space $X_\Q$ is the arithmetic Picard monoid, and its quotient by $\R_+^*$ serves as the target for the Abel-Jacobi map from the infinite symmetric power of $\spzb$. This makes the quotient $X_\Q/\R_+^*$ a natural candidate for the ``infinite Jacobian'' that Bombieri anticipated. The positivity for which he wanted it remains to be proved (see Chapter~\ref{RH}).

Furthermore, the larger adelic space $\mathbb{Q}^\times\backslash \mathbb{A}_{\mathbb{Q}}$ refines this structure by incorporating the ``phase'' information, specifically, the roots of unity associated with the dual of the rank-one groups, thereby extending the moduli problem to \emph{rooted arithmetic divisors}.

\medskip

Within the realm of noncommutative geometry,  the adele class space plays a pivotal role in understanding the intricate interplay between the Riemann hypothesis and algebraic geometry. For instance the 3-dimensionality of $\Spec\,\Z$ mentioned above is related to the peculiar role of the generic point $\eta$ of $\Spec\,\Z$, which is everywhere dense. This is reflected at the adelic level by the density of the ideles inside the adeles, which implies the density of the generic orbit $\eta$ of $\R_+^*$ in $X_\Q$. The geometric interpretation of the Riemann-Weil explicit formulas as a  trace formula exhibits a spectral interpretation of the non-trivial zeros of the Riemann zeta function. They appear as the spectrum of the action of $\R_+^*$ in the cokernel of the restriction map $\mathcal E$ from  $X_\Q$ to the generic orbit $\eta$ of $\R_+^*$. This geometric analogue of the generic point gives this restriction map at the functional level, and its cokernel thus appears as an $H^1(X_\Q,\eta)$ of the pair  $(X_\Q,\eta)$. 

\medskip

There is a crucial difference between this spectral realization as an absorption spectrum and the  Selberg trace formula, in which the zeros of the Selberg zeta function appear as an emission spectrum.
In physics it was a key turning point when the absorption spectra,  observed in the light coming from the sun,  were identified with  emission spectra of chemicals found on earth. We shall discuss this in great detail in the book, but for now let us note that it explains the strategy of the recent work\footnote{Connes, Alain; Moscovici, Henri,  {\it The UV prolate spectrum matches the zeros of zeta.} Proc. Natl. Acad. Sci. USA 119 (2022), no. 22.} involving the prolate wave operator and the Sonin spaces, which starts by transforming\footnote{Connes, Alain; Consani, Caterina,  {\it The scaling Hamiltonian. } J. Operator Theory 85 (2021), no. 1, 259--278. } the absorption spectrum into an emission spectrum by subtracting it from the white light. One obtains in this way, at the semiclassical level, a subspace of the phase space which is no longer invariant under the action of the scaling group $\R_+^*$.  At the quantum level this subspace corresponds to the Sonin space and the lack of  invariance is cured by the prolate wave operator.
\medskip

In conclusion, the intertwining journeys of prime numbers and spacetime highlight the intricate relationship between abstract mathematical constructs and the tangible  world we inhabit. Just as prime numbers unveil their hidden patterns beneath the veneer of randomness, quantum physics and the theory of relativity offer us perspectives on spacetime  that challenge our conventional intuition. Both realms invite us to explore the depths of mystery that underlie the seemingly ordinary, driving us to uncover the profound secrets that shape our understanding of the universe.

\section{The spectral paradigm}

Adapting  the paradigm of
geometry to a  new standard of length,  which  would be  of spectral nature, is a natural problem. As we shall see later in Chapter \ref{Riemann},  the Riemannian paradigm is
based on the Taylor expansion in local coordinates $x^\mu$ of the
square of the  Riemannian line element.  
%\footnote{Note that one should not confuse
%the ``line element" $ds$ with the unit of length. In the classical
%framework, the latter allows one to give a numerical value to the
%distance between nearby points in the form. Multiplying
%the unit of length by a scalar $\lambda$ one divides the line
%element $ds$ by $\lambda$ since $ds$ is measured by its ratio with
%the unit of length.},
 Using Einstein's  summation convention, we can write this in the form
\begin{equation*}
ds^2=\,g_{\mu\,\nu}\,dx^\mu\,dx^\nu.
\end{equation*}
The measurement of the distance  between two points $A$ and $B$ is given by
the formula
\begin{equation}\label{disinf}
d(A,B)=\, \inf\,\int_\gamma\,\sqrt{g_{\mu\,\nu}\,dx^\mu\,dx^\nu},
\end{equation}
where the infimum is taken over all paths $\gamma$ from $A$ to $B$.
 It is often the case 
that taking  a square root  in a brutal manner as in
the above  may hide  a deeper level of understanding. In fact it was exactly 
this issue of taking the square root which led the young Paul Dirac in 1927 to his famous
analogue of the Schr\"odinger equation  for the electron and later to the
theoretical discovery of the positron.

\begin{center}
\begin{figure}[H]
\begin{centering}
\includegraphics[height=240bp]{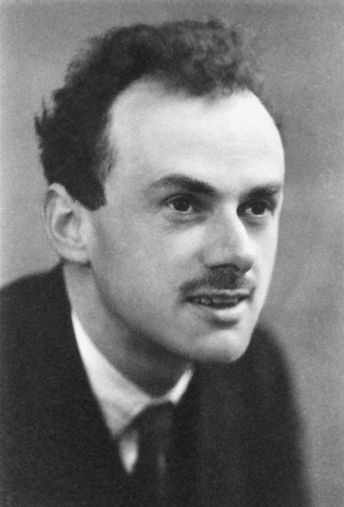}
\caption{Paul Dirac in 1933. Photo: Nobel Foundation.\label{spectrallines}}
\end{centering}
\end{figure}
\end{center}

Dirac was looking for a relativistically  invariant form of the
Schr\"odinger equation. One basic property of the Schr\"odinger equation  is that
it is of first order in the time variable but of second order in the space coordinates and hence is manifestly non-relativistic.  The Klein-Gordon equation,
which is a variation of the classical wave equation, is
relativistically  invariant but is of second order in time. Unlike those of the Schr\"odinger equation, the solutions of the Klein-Gordon equation do not admit a probabilistic interpretation. Dirac found a
way to take the square root of the Klein-Gordon equation  using
Clifford algebras. And in this way he obtained a   relativistically  invariant first-order equation for the electron. In fact  Hamilton
had already written down a similar square root, that of the Laplacian of 3-space, using   his quaternions. We should also add that   Euler
could almost be credited with the discovery of quaternions since he had explicitly
written their multiplication rule in order to show that the product
of two sums of 4 squares is a  sum of 4 squares.\endnote{Euler's theorem on the products of sums of four squares states that the product of two sums of four squares is itself a sum of four squares. Specifically, if
\[
A = a_1^2 + a_2^2 + a_3^2 + a_4^2 \quad \text{and} \quad B = b_1^2 + b_2^2 + b_3^2 + b_4^2,
\]
then the product $A \cdot B$ can also be expressed as a sum of four squares:
\[
A \cdot B = c_1^2 + c_2^2 + c_3^2 + c_4^2,
\]
where the new coefficients $c_1, c_2, c_3, c_4$ are given by:
\[
\begin{aligned}
    c_1 &= a_1 b_1 - a_2 b_2 - a_3 b_3 - a_4 b_4, \\
    c_2 &= a_1 b_2 + a_2 b_1 + a_3 b_4 - a_4 b_3, \\
    c_3 &= a_1 b_3 - a_2 b_4 + a_3 b_1 + a_4 b_2, \\
    c_4 &= a_1 b_4 + a_2 b_3 - a_3 b_2 + a_4 b_1.
\end{aligned}
\]
This formula generalizes the algebraic structure of sums of two squares to four squares and is a special case of the composition laws for  quadratic forms. This result was developed by Leonhard Euler  and foreshadows later developments in quaternion algebra and normed division algebras.}

\medskip 

So what is the relation between Dirac's square root of the Laplacian
and the above issue of taking the square root in the formula for the
distance $d(A,B)$?  The point is that one can use Dirac's operator, in its Riemannian version due to Atiyah and Singer on a spin manifold,  
and rewrite the same  distance function \eqref{disinf} in the
following manner,
\begin{equation}\label{dissup}
d(A,B)=\,\sup\, \{ \ \vert f(A) - f(B) \vert \,;\, f \in {\mathcal
A}\, , \Vert [D,f] \Vert \leq 1\,\}.
\end{equation}
 Here $[D,f]$
denotes the commutator $[D,f]=Df-fD$ of the two operators and $\Vert
[D,f] \Vert $ is its operator norm. 

\medskip

Now a manifold 
 $X$ is encoded through the algebra $\cA$ of functions on $X$
and  this algebra is concretely represented
as operators in a Hilbert space $\cH$, which is here the Hilbert space
of square-integrable spinors. The ingredient that allows one to measure
distances is the operator $D$, which is the Dirac operator in the
above case of ordinary Riemannian geometry. The new formula
\eqref{dissup} gives the same result as the geodesic distance
formula \eqref{disinf} but it is of a quite different nature.
Indeed, instead of drawing a path from $A$ to $B$ in our space, \ie
a map from the interval $[0,1]$ to $X$, we use maps from $X$ to the
real line. In general for a given space $X$ it is not always possible to
join two points by a continuous path, and thus the formula
\eqref{disinf} is limited in its applications to spaces which are
{\em arcwise connected}. And of course $X$ must be a smooth manifold to start with.  By contrast,  by a theorem of topology
any compact Hausdorff space $X$ admits plenty of continuous functions and the
corresponding algebra of continuous functions can be concretely
represented in Hilbert space. Thus the new formula \eqref{dissup}
can serve as the basis for the measurement of distances and hence of
the geometry of the space, provided we fix the operator $D$ acting in the same Hilbert space. 

\medskip 
 What is the intuitive meaning of $D$? Note that formula
\eqref{dissup} is based on the lack of commutativity between $D$ and
the coordinates $f$ on our space. Thus there should be a tension
that prevents $D$ from commuting with the coordinates. This tension
is provided by the following key hypothesis:  {\em  the inverse of
$D$ is an infinitesimal}.\footnote{When $D$ has a kernel, which is finite-dimensional, its inverse is taken on the orthogonal complement of the kernel.}    It is at this point that the novelty of noncommutative geometry enters the scene in the form of the quantized calculus. In this calculus continuous and discrete  variables do coexist but at the price of   not  commuting with each other. The infinitesimal variables are of a discrete nature and hence cannot commute with continuous variables. It is this key fact that provides the needed tension.  
 But there is more, because of the
following equation which gives to the inverse of $D$ the heuristic
meaning of the {\em line element}\footnote{Note that $D$ has the
dimension of the inverse of length.}:
$$
ds = D^{-1}\,.
$$
In physics language the right-hand side appears as the fermion propagator for Feynman graphs and  is heuristically  pictured  as a very small straight line between two points. Moreover, as we shall see in this  book, the transition from formula \eqref{disinf} to \eqref{dissup} parallels the evolution of the unit of length in the metric system. 

\begin{center}
\begin{figure}[H]
\begin{centering}
\includegraphics[scale=0.3]{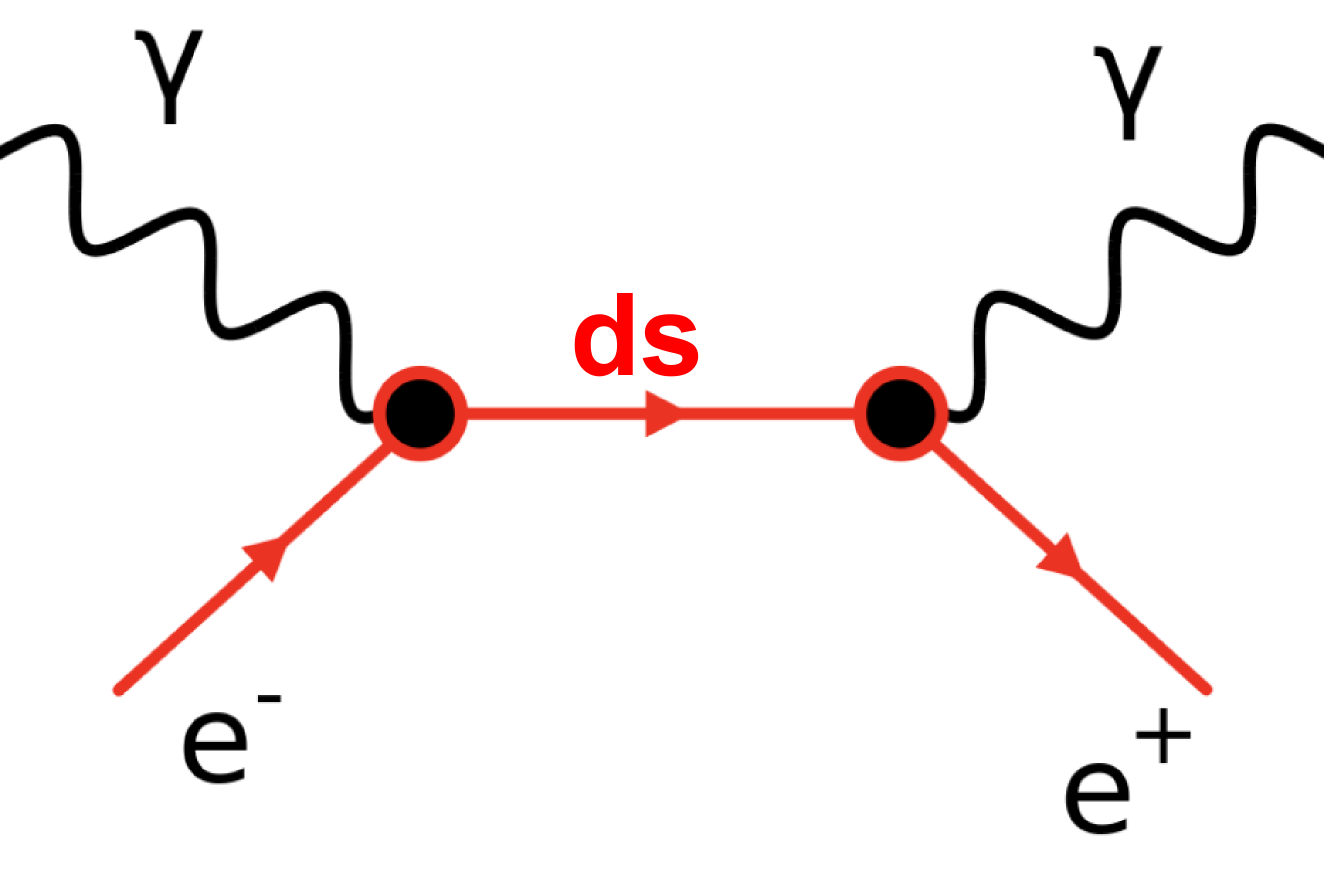}
\caption{Fermion propagator $ds$.}
\end{centering}
\end{figure}
\end{center}

\smallskip
Thus one can think of a geometry as a concrete Hilbert space
representation not only of the algebra of coordinates on the space
$X$ we are interested in, but also of its infinitesimal line element
$ds$. In the usual Riemannian case this representation is moreover
irreducible. Thus in many ways this is analogous to thinking of a
particle as Wigner taught us, \ie as an irreducible representation
(of the Poincar\'e group).

\medskip 

One immediate advantage of this point of view on geometry is that it
uses directly the algebra of coordinates on the space $X$ one is
interested in, rather than its set-theoretic nature. In particular
it no longer demands that this algebra be commutative.

\medskip 

There are very natural geometric spaces, such  as the
space of geodesics of a Riemann surface, or more generally spaces of
leaves of foliations,  which, even though they are `sets',  are better
described by a noncommutative algebra. The point is simple to
understand: these spaces are constructed by the  process of passing
to the quotient and this cannot be done at once since it is
impossible to select a representative in each equivalence class in a measurable way.
Thus the quotient is encoded by the equivalence relation itself and
this generates the noncommutativity, exactly as in the case of the
original discovery of Heisenberg from the Ritz-Rydberg composition
law of spectral lines. When it is possible to select a representative in each
equivalence class (as it is for instance for the geodesics on the
round sphere), the algebra obtained is
equivalent (in a sense called ``Morita equivalence")   to a commutative one, so that nothing
is lost in simplicity. But one can now comprehend algebraically
spaces of geometric nature which would seem intractable otherwise, a
simple example being the space of geodesics on a torus, or, even
simpler, the subspace obtained by restricting to those geodesics with
a given irrational slope. One obtains in this way the noncommutative torus,
hard to ``visualize" but whose subtleties are perfectly accessible
through algebra and analysis.

\medskip

In noncommutative geometry a geometric space $X$ is described by the
corresponding algebra $\cA$ of coordinates, which is now no longer
assumed to be commutative, \ie by an involutive algebra $\cA$
concretely represented as operators in a Hilbert space $\cH$, and by the
line element $ds$ which is an infinitesimal, concretely represented
in the same Hilbert space $\cH$.    Thus in noncommutative
geometry the basic classical formula \eqref{disinf} is replaced by
\eqref{dissup} where $D$ is the inverse of the line element $ds$.

\medskip 

The precise mathematical encoding of such structures is given by what has been traditionally referred to as a {\it spectral triple} $({\mathcal A},{\mathcal H},D)$, a foundational structure in noncommutative geometry that plays a role analogous to that of a Riemannian manifold in the commutative setting. However, while the term  ``spectral triple" provides technical precision and has served the mathematical community well for decades, it focuses primarily on the algebraic enumeration of components rather than conveying the geometric essence these objects embody. The terminology emphasizes the formal structure, \ie three mathematical objects arranged together, but offers little insight into the profound geometric content they encode or their role as generalized spaces. This semantic limitation can obscure the fundamental geometric intuition that these structures represent noncommutative analogues of Riemannian manifolds, complete with metric information, coordinate systems, and differential structure.
For this reason, we introduce the term {\it spectral shape} to emphasize the geometric nature of these mathematical objects when discussing their conceptual content.

\medskip

A {\it spectral shape} encodes the geometry of a potentially noncommutative space through spectral data, where the Dirac operator $D$ governs the metric structure and the algebra $\mathcal{A}$ provides the coordinate system. The term {\it spectral} highlights the central role of spectral analysis in reconstructing geometric properties, while {\it shape} emphasizes that these structures represent geometric objects, \ie generalized spaces that may be noncommutative, singular, or otherwise beyond classical description, yet retain essential geometric character through their spectral encoding. This terminology connects naturally to the broader field of spectral shape analysis, where geometric properties are understood through spectral data of differential operators, and provides immediate geometric intuition that facilitates both learning and cross-disciplinary communication. To summarize:

\medskip
\begin{Large}
\begin{graybox}
\centerline{A spectral triple encodes a spectral shape.}
\end{graybox}
\end{Large}

\medskip

The essence of any geometry lies in the notion of {\it space} that it defines and strives to study.  Different geometries revolve around distinct types of spaces. Therefore, in every geometry, the primary objective is to establish a more or less axiomatic definition of the spaces under consideration. Centuries of mathematical experience have revealed that good axioms possess the following characteristics:
\begin{itemize}
\item Simplicity: The axioms should be straightforward and not overly complicated.
\item Generality: There should be numerous examples that satisfy the given axioms.
\item Theorem-worthiness: Interesting and profound theorems can be derived from these axioms.
\item Applicability: The spaces described by these axioms should find valuable applications in various mathematical domains and
 even  in   disciplines such as physics.
\end{itemize}

The new paradigm of {\it spectral shape} indeed  meets  the criteria we put forward  above  for a good notion of geometric space.  In addition,   it passes  a number of tests to
qualify as a replacement for Riemannian geometry in the
noncommutative world:
\medskip
\begin{itemize}
  \item It contains the Riemannian paradigm  as a special case.
  \item It does not require the commutativity of coordinates.
  \item It covers the spaces of leaves of foliations.
  \item It covers spaces of fractal,  complex, or infinite dimensions.
   \item It applies to the analogue of symmetry groups (compact quantum
   groups).
  \item It provides a way of expressing the full Standard Model
  coupled to Einstein gravity as pure gravity on a modified spacetime geometry.
  \item It allows for quantum corrections to the geometry.
\end{itemize}

The reason why the quantum  corrections can be taken into account is
that the physical  meaning of the line element $ds$ is that of the
propagator for fermions, which receives quantum corrections in the
form of ``dressing". More precisely, in the formalism of quantum field theory  renormalization,  an  internal leg of a Feynman diagram receives corrections (called dressings) in the form of infinite sums in powers of Planck's constant.  The  paradigm of {\it spectral shapes}
is also shown to be compatible with compact quantum groups, which originally emerged independently of noncommutative geometry, where they play the role of Lie groups.

\medskip
The traditional notions of  geometry all have natural analogues in
the spectral framework\footnote{cf. {\it Noncommutative Geometry} by Alain Connes}.
Some notions, such as that of dimension, become more elaborate. 
The
dimension of a noncommutative geometry is not just a number but a
spectrum, the \emph{dimension spectrum},  which is the subset of the
complex plane  at which the spectral zeta functions have singularities. The notion of curvature appears from the ultraviolet behavior of the spectrum of the line element suitably localized to the algebra.

\medskip 

Noncommutativity also brings new features which have no counterpart
in the commutative world. In fact we already saw this in Section~\ref{STandNCG} with
the inner automorphisms (conjugation by unitaries), which are trivial in the commutative case
but correspond to the internal symmetries in physics in the
noncommutative case. A similar phenomenon occurs also at the level
of the metric, \ie of the operator $D$. To understand what happens
one needs to realize first that some noncommutative algebras can be
intimately related to each other without being the same.  For
instance an algebra $\cA$ shares most of its properties with the
algebra $M_n(\cA)$ of $n\times n$ matrices over $\cA$. Of course if
$\cA$ is commutative this is no longer the case for $M_n(\cA)$, but
the theory of ``vector spaces\endnote{In technical terms one deals
with finite projective modules over $\cA$. When $\cA$ is replaced by the algebra $\cB$ of endomorphisms of such a module, the module is assumed to be a generator.} over $\cA$" is unchanged
when one replaces $\cA$ by $M_n(\cA)$ or more generally by the
algebra $\cB$ of endomorphisms of such a vector space over $\cA$.
This relation between noncommutative algebras is called {\it Morita
equivalence} and gives an equivalence relation between algebras.\endnote{Two unital  rings \( R \) and \( S \) are said to be {\it Morita equivalent} if their module categories are equivalent, \ie there exists an equivalence of categories:
\[
\text{Mod-}R \simeq \text{Mod-}S,
\]
where \(\text{Mod-}R\) and \(\text{Mod-}S\) denote the categories of right  \(R\)-modules and  right  \(S\)-modules, respectively.
This equivalence implies that the categories of  \(R\)-modules and \(S\)-modules share many important properties, such as projectivity, injectivity, and homological invariants like Ext and Tor. More precisely, we have:

\begin{itemize}
    \item {\it Bimodule Realization:} Morita equivalence is realized via an \( (S, R) \)-bimodule \( P \) such that \( P \) induces a functor:
    \[
    - \otimes_S P : \text{Mod-}S \to \text{Mod-}R,
    \]
    which is an equivalence of categories.
    \item {\it Companion Bimodule:} The equivalence has an inverse given by an \( (R, S) \)-bimodule \( Q \), satisfying:
    \[
    P \otimes_R Q \cong S, \quad Q \otimes_S P \cong R.
    \]
    \item {\it Preservation of Structure:} Morita equivalence preserves:
    \begin{itemize}
        \item Projective modules,
        \item Injective modules,
        \item Simple modules (up to equivalence),
        \item Homological dimensions such as global dimension.
    \end{itemize}
\end{itemize}
Here are a couple of examples: 
\begin{itemize}
 \item {\it Matrix Rings:} If \( R \) is a ring, the ring of \( n \times n \) matrices over \( R \), denoted \( M_n(R) \), is Morita equivalent to \( R \). The equivalence is established using the bimodule \( P = R^n \), viewed as a right \( R \)-module and a left \( M_n(R) \)-module.
    \item {\it Corner Rings:} If \( e \) is a full idempotent in \( R \), the corner ring \( eRe \) is Morita equivalent to \( R \). (An idempotent $e$  is called full  if $ReR =R$.) 
\end{itemize} }  At
the intuitive level two Morita equivalent algebras describe the same
noncommutative space, although Morita equivalence does not preserve the group of automorphisms, which is how the internal symmetries arise. Given a spectral triple $(\cA,\cH,D)$ one
would like to transport the geometry to a Morita equivalent algebra
$\cB$ as above. This is easily done for the Hilbert space, but when
one tries to transport the metric, \ie the operator $D$, one finds
that there is a choice involved: that of a connection.
 Any algebra  is Morita equivalent to itself
 and  the above ambiguity generates a bunch of metrics $D_A$, where $A$ is the connection, which are
 ``internally related" to the given one $D$. In this way
  one gets the inner deformations of the spectral triple, which
  account  for the gauge bosons in the physics context.

\medskip 

So much for the metric aspects, but  what about the selection of a square root? 
This   choice, which amounts  in standard geometry to the selection of a spin structure, serving as a refined substitute for choosing an orientation, turns out to be intricately linked to the fundamental concept of a manifold. While we have a well-defined procedure for constructing manifolds by piecing together charts, grasping the conceptual underpinnings and global characteristics of the spaces underlying these manifolds is far less straightforward. For instance, even within the same homotopy type entirely distinct manifolds  exist, differing  topologically from each other and distinguished by the fundamental invariant, the Pontryagin classes.  In a preliminary sense, disregarding complexities arising from the fundamental group and specific properties of dimension four, selecting a manifold within a particular homotopy type amounts to promoting the Spivak normal spherical fibration to a vector bundle. Then, as discovered  by Dennis Sullivan, the obstruction and freedom in doing so  are  encoded, away from the prime 2, by Poincaré duality in a more refined homology theory termed $KO$-homology. The choice of a fundamental class in $KO$-homology  will have fundamental importance in that it will embody at a topological  level the essential ingredient of a manifold as  a space given by its fundamental class in this refinement of ordinary homology.  The operator-theoretic formulation of cycles in $KO$-homology emerged as a byproduct of the Atiyah-Singer Index Theorem. This was initially identified by Atiyah and further developed by Brown, Douglas, and Fillmore. This line of work culminated in Kasparov’s development of a bivariant $K$-theory.  $KO$-homology exhibits periodicity relative to the dimension with a period of eight, raising questions about the appearance of numbers modulo eight in its formulation. It is crucial  that all these concepts make perfect sense in the noncommutative realm,  giving rise,  in the context of geometry, to the notion of {\it real spectral triples.}

\medskip 

\section{Plan of the book}

 Our objective in this introduction has been to give a  swift and illuminating survey, illustrating  some of the main  concepts  and tools that constitute the  landscape of noncommutative geometry,  and as such it should be valuable for gaining a first   impression of the subject matter of the book.  
  In the chapters that follow, we deal with two main challenges. The first is to navigate the transition from our intuitive understanding of geometry to its more abstract algebraic representation. The second challenge invites us to embrace the peculiarities  of the quantum world.  

\begin{itemize}
\item To ease our venture into these  topics, we  give  an accessible introduction to the mathematical language in Chapter \ref{Language}. 
\item We then  explore  the  duality between geometric intuition and algebraic reasoning in Chapter \ref{Duality}.
 \item This foundation paves the way for a deeper study of   the theory of algebraic equations, culminating in an  exposition of Galois's  theory of ambiguity  in Chapter \ref{Galois}. We describe at the end of this chapter several recent developments illustrating the fertility of Galois's ideas. 
\item Chapter \ref{Riemann}   gives  the historical evolution of geometric concepts, as profoundly influenced by Riemann’s seminal Habilitation Lecture. We will explore how Riemann’s visionary perspectives on geometry  paved the way for the operator-theoretic embodiment of the  {\it  line element}, a cornerstone concept in noncommutative geometry. From the vantage point of physics, this line element transforms into the fermion propagator, whose spectral invariants are fundamental in governing the forces of nature. 
\item  The profound  importance of {\it spectra}, the central theme of Chapter \ref{Spectrum}, is far-reaching. In the realm of physics, spectra are akin to a universal language, a script through which we decode the mysteries of the universe. Remarkably, through the lens of quantum mechanics, this concept aligns seamlessly with the mathematical notion of  spectrum for operators in  Hilbert space. This interaction  between  physics  and  mathematics illustrates the power of mathematical concepts directly connected with the  workings of nature.
\item
Grasping the contents of this book hinges on a thorough understanding of quantum theory, a topic  we take up  in Chapter \ref{Quanta}. The chapter  begins by revisiting the profound crisis that fundamentally challenged the bedrock of classical physics at the close of the nineteenth century. Through this historical lens, we'll trace the evolution of quantum theory, finding out  how it emerged  amidst the turmoil of scientific uncertainty. This narrative not only lays the groundwork for the concepts to follow but also provides a deeper appreciation of the quantum revolution's impact on our understanding of the physical world. 
\item
We discuss  a crucial development  in the history  of quantum mechanics in Chapter \ref{quantumtheory}: Heisenberg's groundbreaking discovery of matrix mechanics.  A key takeaway from quantum mechanics is the Dirac operator and its eventual abstraction in the concept of {\it spectral shape}. In this chapter we shall cover the basics of Dirac's  theory of  a spinning relativistic electron. 
\item Chapter \ref{Ode} is a short discussion of the key role of the Dirac operator in geometry, and an ode to the great achievement of Dirac in discovering a natural square root of the Laplacian, with a discussion of the role of square roots in general in mathematics and physics. 
\item In Chapter \ref{GeomSpec} we give an introduction to {\it spectral geometry},  a subject  which in general  studies the relation between  spectrum   and  shape, that is to say spectrum and geometry.   This prepares the ground  for  Chapter \ref{SpectralShapes}  where we shall see how the  ideas of spectral geometry lead to a new notion of space, that of {\it spectral  shapes}   in  noncommutative geometry.
\item A key ingredient  of  Chapter  \ref{VNRings} is the exploration of the genesis of the theory of {\it von Neumann factors}, an integral  concept in noncommutative geometry, illustrating its profound impact and ongoing relevance in the field. We shall recall 
 von Neumann's rigorous  formulation of quantum statistical mechanics  based on  Hilbert space operators (presented with his entropy in Chapter~\ref{EntropyChapter}). Von Neumann's work brought forth a set  of powerful mathematical tools that propelled operator algebras and  their applications  to new heights and continues to be relevant today. 
\item Chapter \ref{EntropyChapter} gives a brief history of entropy  starting with the celebrated work of Sadi Carnot on the efficiency of heat engines and the second law of thermodynamics. We shall look at entropy in statistical mechanics and kinetic theory as well as the information  entropy of Shannon and von Neumann's entropy in  quantum statistical mechanics. In Chapter~\ref{SpectralShapes} we shall revisit this von Neumann entropy and express it in spectral terms.  A major theme of Chapter \ref{EntropyChapter} is to show that the natural mathematical language of classical thermodynamics is a semifield of characteristic one, and that quantization points toward a field extension of the real numbers encoding the $\hbar$ dependence of the scalars involved in quantum field theory.
\item  In  Chapter \ref{RH}, we begin  a  journey into the enigmatic world of prime numbers and the Riemann hypothesis (RH). It  begins  with Euler's pioneering work on the zeta function on  the real line. We then explain   the significance of the zeta function's zeros in the complex plane, a topic that has captivated mathematicians for more than 150 years now. This exploration  paves the way for cutting-edge developments that intertwine with noncommutative geometry.  We provide the reader  with a comprehensive understanding of how noncommutative geometry offers new perspectives and tools to think about  these longstanding mathematical mysteries. This exploration results in  a natural noncommutative space intimately related to prime numbers, which manifests itself in a spectral manner involving the zeros of the Riemann zeta function. 
\item  In Chapter  \ref{NCSpaces} we give a rather detailed discussion of {\it noncommutative spaces}, their genesis and their types.  Roughly speaking the relation between noncommutative spaces and spectral shapes  is like the relation between topological spaces and Riemannian manifolds. We said ``roughly" since in the noncommutative world there are many surprises and new phenomena that  have no 
classical  analogues, like complex dimensions and the dimension spectrum. 
\item In Chapter \ref{NCtools} we describe three of the new tools used  to analyze noncommutative spaces. The first is the construction of $K$-theory classes from the homotopy quotient describing the quotient space up to homotopy, as achieved by the Baum-Connes assembly map. The second is cyclic cohomology, with its role in higher index theory. The third is the quantized calculus.
\item Finally,  Chapter    \ref{SpectralShapes} outlines   the emerging geometric paradigm,  conceptualized and named {\it spectral shape}. We begin by demonstrating how this new paradigm  encompasses the traditional Riemannian approach, yet introduces a novel perspective: distances are measured using waves  instead of geodesics. We replace the traditional notion of the line element with the propagator of fermions, that is, the inverse of a Dirac operator. This  change of perspective mirrors the historical evolution of the unit of length in physics. For instance, consider the meter: initially embodied in a platinum bar, it underwent a revolutionary transformation in the 20th century. The meter's definition evolved to be based on the wavelength of a specific hyperfine transition of cesium\footnote{More precisely, the meter was redefined in 1960 as 1\,650\,763.73 wavelengths of a spectral line of krypton-86, and since 1983 it has been the distance traveled by light in vacuum in 1/299\,792\,458 of a second, the second being itself defined by the hyperfine transition of cesium; see Chapter \ref{SpectralShapes}.}, symbolizing a leap from classical to quantum understanding. This analogy beautifully explains  the essence of our journey from the concrete  to the abstract, reflecting the broader transition from classical to quantum perspectives in physics.
This shift allows for a more intricate understanding  of spacetime's fine structure, as influenced by the forces of nature. These forces are exemplified in the interplay between the Standard Model of particle physics and Einstein's theory of gravitation. Central to this discussion is the action principle, which we articulate through the spectral invariants associated with the operator-theoretic line element. This chapter not only maps the contours of this new paradigm but also highlights its potential to redefine our understanding of the geometric fabric underlying our universe.
\end{itemize}
\medskip 

We conclude our book with an epilogue, aiming to present a panoramic view of noncommutative geometry and its interactions with various theories in mathematics and physics. As promised earlier in this introduction, we give  an overview of the noncommutative landscape, showing a multitude of theories and how they branch out from the notion of noncommutative space.

 \newpage
\theendnotes
\setcounter{endnote}{0}

\chapter{The nature of mathematics}

\label{Language}

\section{A first look at mathematical language}

\begin{quote}
{\it ``Now, and in the time to be, I think it will pay for you to zero in on being precise with your language. Try to build and treat your vocabulary the way you are to treat your checking account. Pay every attention to it and try to increase your earnings.''}\\
--- Joseph Brodsky
\end{quote}

Mathematics is written in a language of its own. Words such as theorem, lemma, proof, conjecture, counterexample, group or field have precise meanings in it, even those borrowed from everyday speech, and its grammar uses letters as names: for a number not yet known, a triangle chosen at random, a motion of the plane. One sentence of this language can speak of infinitely many cases at once, every triangle or every whole number, and a proof then settles them all for good, in steps that anyone can check.

\medskip

That a letter is a name is among the first things to learn, and a well-known joke shows what happens when it is forgotten. Asked to ``Find $x$'' beside a right triangle with legs of $3$ and $4$ centimeters, a pupil circled the letter and wrote ``Here it is''.

\begin{center}
\includegraphics[scale=0.5]{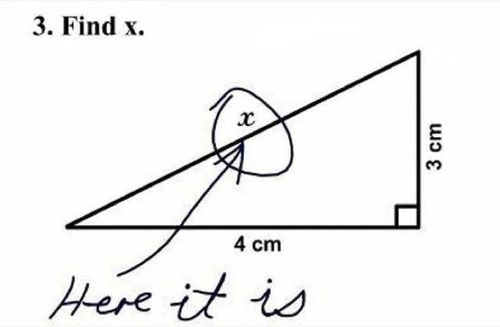}
\end{center}

\noindent The question wanted the number $5$, the length in centimeters of the third side, which the Pythagorean theorem gives, since $3^2+4^2=25=5^2$. The joke works because the pupil took $x$ for a mark on the page, whereas in mathematics it is a name, here the name of a number that we do not know yet.

\medskip

We shall learn the rest of the language by using it, first on a single theorem, Morley's, which the next section follows from its statement to a complete proof. A tension runs through the whole chapter: mathematics demands words with exact meanings, and yet its language keeps moving, and some of its most fruitful words were used long before anyone could say exactly what they meant.

\section{Morley's theorem, from a figure to a proof}

\begin{quote}
{\it ``Sir, I have found you an argument; but I am not obliged to find you an understanding.''}\\
--- Samuel Johnson
\end{quote}

\begin{figure}[H]
\begin{center}
\includegraphics[scale=0.7]{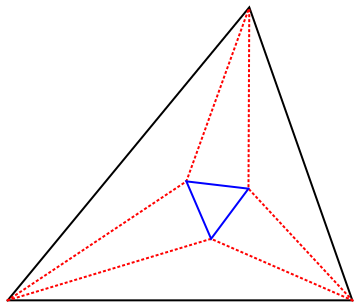}
\end{center}
\caption{Morley's triangle.}\label{MorleyFig}
\end{figure}

Figure~\ref{MorleyFig} shows a triangle, the dotted lines that cut each of its angles into three equal parts (the trisectors), and in the middle a smaller triangle, whose corners are the points where the two trisectors adjacent to the same side meet. However the first triangle is chosen, this middle triangle is equilateral. This is Morley's theorem, and it is so unexpected that it is often called Morley's miracle.

Why a miracle? The triangle we start from is as free as a triangle can be: two of its angles can be anything, provided they add up to less than $180^\circ$, and so can its size. The triangle that comes out has no freedom left in its shape. The starting triangle need have no symmetry at all, and yet the result has all the symmetries of the equilateral triangle.

\begin{figure}[H]
\begin{center}
\includegraphics[scale=0.7]{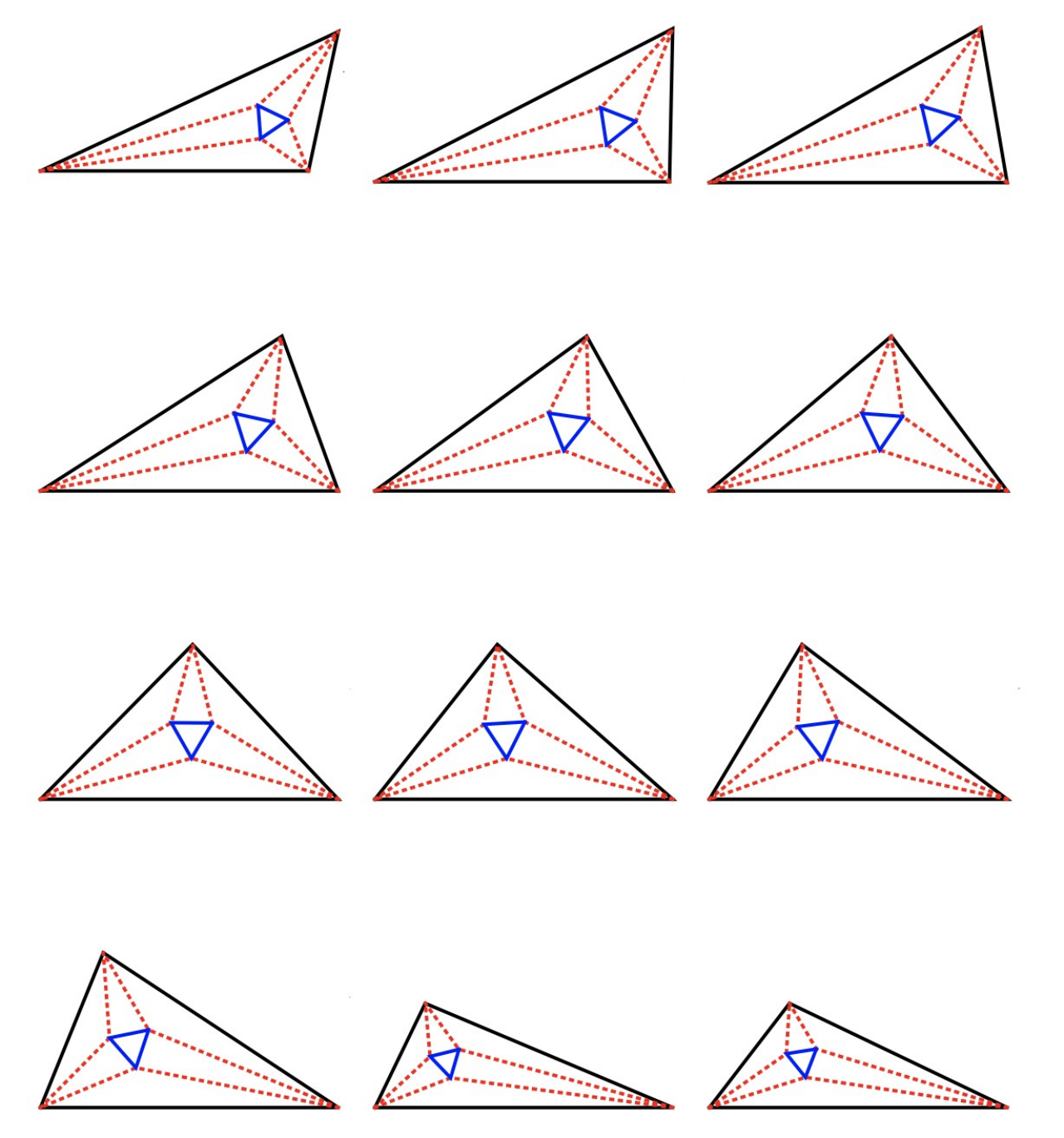}
\end{center}
\caption{Morley triangles.}\label{MorleyViews}
\end{figure}

Figure~\ref{MorleyViews} is convincing, but a drawing is only as accurate as the thickness of its lines, and before the end of this section we shall meet pictures that say yes when the truth is no. Only a proof covers every triangle at once.

\subsection{Turning the figure into motions}

The proof does not stare at the figure; it moves it. Cutting an angle into three becomes taking a third of a rotation, and the corners of Morley's triangle become points that certain motions leave in place.

\medskip

Name the vertices $A$, $B$, $C$ in counterclockwise order, and use the same letters for the angles at these vertices. Let $f$ be the counterclockwise rotation about $A$ by $2A/3$, two thirds of the angle at $A$, and let $g$ and $h$ be the counterclockwise rotations about $B$ by $2B/3$ and about $C$ by $2C/3$. We write $gh$ for the motion that applies $h$ first and then $g$, so that $gh(X)=g(h(X))$ for every point $X$.

\medskip

\begin{figure}[H]
\begin{center}
\includegraphics[scale=0.57]{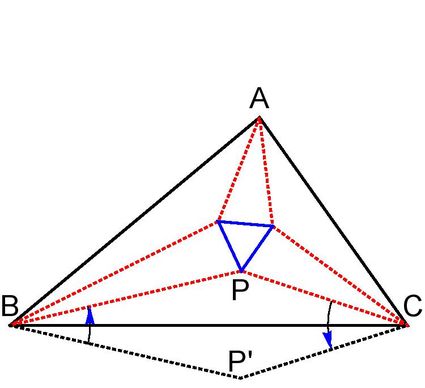}
\end{center}
\caption{The corner $P$ of Morley's triangle is the fixed point of $gh$: the rotation $h$ about $C$ takes $P$ to $P'$, and the rotation $g$ about $B$ brings $P'$ back to $P$.\label{ptP}}
\end{figure}

Let $P$ be the corner of Morley's triangle next to the side $BC$, where the trisectors from $B$ and from $C$ adjacent to that side meet (Figure~\ref{ptP}). The rotation $h$ turns $P$ about $C$ by $2C/3$. Since the line $CP$ makes the angle $C/3$ with the side $CB$, this turn carries $P$ across that side, to its mirror image $P'$. Then $g$ turns $P'$ about $B$ by $2B/3$, and for the same reason brings it back to $P$. Thus $gh$ leaves $P$ where it is. A motion that keeps distances and orientation and leaves $P$ in place is a rotation about $P$; this one is not the motion that moves nothing, because it moves $C$ (which $h$ leaves in place and $g$ moves), so $P$ is the only point that it leaves in place. This is our first lemma: $P$ is the fixed point of $gh$. In the same way, the corner $Q$ next to $CA$ is the fixed point of $hf$, and the corner $R$ next to $AB$ is the fixed point of $fg$.

\begin{figure}[H]
\begin{center}
\includegraphics[scale=0.7]{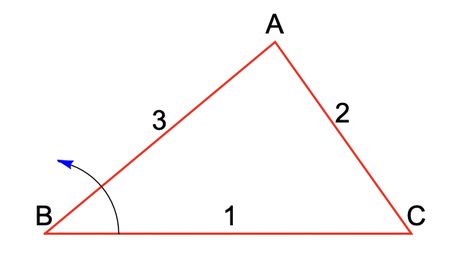}
\end{center}
\caption{Reflecting in side $1$, then in side $3$, turns the plane about $B$ by twice the angle at $B$: $g^3=s_3s_1$.}\label{SymSym}
\end{figure}

The second lemma, a relation between $f$, $g$ and $h$, is proved with mirrors. Let $s_1$, $s_2$, $s_3$ be the reflections in the lines that carry the sides $BC$, $CA$, $AB$, numbered $1$, $2$, $3$ in Figure~\ref{SymSym}. Reflecting first in line $1$ and then in line $3$ turns the plane about $B$ by twice the angle $B$. Indeed, both reflections keep $B$ in place, and if we measure directions at $B$ from the line $BC$, the first one changes a direction $t$ into $-t$, and the second, a reflection in a line at the angle $B$, changes $-t$ into $2B+t$. Three turns by $g$ also make a rotation about $B$ by $2B$, so $g^3=s_3s_1$, and in the same way $f^3=s_2s_3$ and $h^3=s_1s_2$. Motions can be composed in any grouping without changing the result, a rule called associativity, so each reflection can be brought next to its twin:
$$
f^3g^3h^3=(s_2s_3)(s_3s_1)(s_1s_2)=s_2(s_3s_3)(s_1s_1)s_2=s_2s_2=1,
$$
since a reflection performed twice puts every point back in place. Here $1$ denotes the motion that moves nothing.

The motions of the plane that keep distances form what mathematicians call a group: any two of them can be performed one after the other, and each of them can be undone. The two statements we have just proved are lemmas. The word marks a rank, not a degree of certainty: a lemma is as true as a theorem, and we care about it for what it allows us to reach.

\medskip

Neither lemma, nor the two together, can show that Morley's triangle is equilateral. Their proofs use only reflections and rotations, and they work just as well on a sphere, whose lines are the great circles (except that a rotation of the sphere leaves two opposite points in place, $P$ being one of them); yet on the sphere, as we shall see, Morley's theorem fails. The proof must therefore use something that the plane has and the sphere lacks. In the plane the angles of a triangle add up to $\pi$, and angles of turn add up when rotations are composed; on the sphere the angles of a triangle add up to more than $\pi$, and two rotations about different points make a rotation whose angle is in general not the sum of theirs. A failure in a wider setting often shows what a proof must use, and here algebra is the way to use it.

\subsection{From geometry to algebra}
\label{GeoAlg}

\begin{quote}
{\it ``As long as algebra and geometry have been separated, their progress has been slow and their uses limited; but when these two sciences have been united, they have lent each other mutual support and have marched together towards perfection.''}\\
--- Joseph-Louis Lagrange
\end{quote}

\begin{figure}[H]
\begin{center}
\includegraphics[scale=0.22]{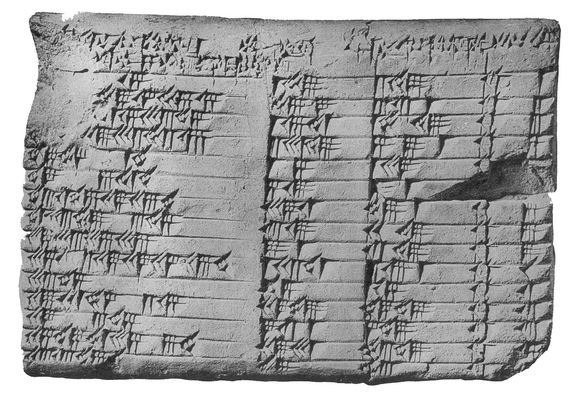}
\end{center}
\caption{Babylonian tablet Plimpton 322 believed to have been written around 1800 BC. It has a table of 15 Pythagorean triples, the largest being $18541^2 = 13500^2 + 12709^2.$}\label{Plimpton}
\end{figure}

Crossings of this kind are as old as algebra. A length and an area are quantities of different kinds, which geometry never adds; but once both have a price, they add up like any two sums of money. If land costs $a$ per square meter and fencing costs $b$ per meter, a square field of side $x$ costs $ax^2+4bx$, and to know how large a field a sum $c$ can buy, one must solve the equation of degree two $ax^2+4bx=c$. We believe that money could well be where algebra began.\endnote{This role of money as a device to combine in a meaningful manner apparently unrelated entities could give an explanation to the ``creation of meaningless math problems'' mentioned in the book of David Mumford ``Numbers and the World'' as follows at the beginning of Chapter V, in the Section ``Babylon'': {\it ``Curiously, the creation of meaningless math problems goes back to the earliest known mathematical documents. A truly ridiculous question was posed four thousand years ago on a Babylonian tablet inscribed with cuneiform and concerns solving for numbers involved with building a wall. You are given the sum of the number of laborers, number of days needed and the number of loads of bricks used and must work out the number in each! Of course, such a sum has no significance whatsoever and no overseer would ever need to solve any problem like this. Never mind: the problem was probably devised to test the poor student's knowledge of the quadratic formula.''}} Babylonian scribes posed problems that mix quantities in this way four thousand years ago, and the tablet of Figure~\ref{Plimpton} shows how far their arithmetic went.

Our own crossing goes through the complex numbers. The point with coordinates $(x,y)$ becomes the number $x+iy$, where $i^2=-1$. (How mathematicians came to accept these numbers, through cubic equations rather than through $x^2+1=0$, is told later in this chapter.) Multiplying by $e^{i\theta}=\cos\theta+i\sin\theta$ turns the plane about $0$ by the angle $\theta$. The rotation by $\theta$ about a point $c$ is therefore the map $z\mapsto c+e^{i\theta}(z-c)$, of the form $z\mapsto az+b$ with $a=e^{i\theta}$ and $b=(1-a)c$, and a translation is such a map with $a=1$. Composing two such maps multiplies the factors $a$, since $a(a'z+b')+b=aa'z+(ab'+b)$, so the angles of turn add up: this is the bookkeeping that the sphere lacks.

\medskip

Maps of the form $x\mapsto ax+b$, with $a\neq 0$, make sense for numbers of any kind that can be added, subtracted, multiplied, and divided by anything but $0$, with the usual rules, among them $ab=ba$. Such a system of numbers is called a commutative field. The rational, the real and the complex numbers are examples, and so are the integers modulo $7$: the seven remainders $0,1,\dots,6$ of division by $7$, added and multiplied as usual and then replaced by their remainders; there, dividing by $3$ means multiplying by $5$, since $3\times 5=15$ leaves the remainder $1$. For a commutative field $K$, these maps form a group, the affine group of $K$. We write $\alpha(f)=a$ when $f(x)=ax+b$, so that $\alpha(fg)=\alpha(f)\alpha(g)$. If $\alpha(f)\neq 1$, the equation $f(x)=x$ has exactly one solution, the fixed point
$$
\operatorname{fix}(f)=\frac{b}{1-a},
$$
while if $\alpha(f)=1$, then $f$ is a translation $x\mapsto x+b$, which has no fixed point unless $b=0$.

\medskip

Frank Morley (1860-1937) found his theorem in 1899, as a by-product of work on cardioids. Almost a century later, one of us heard of it at a lunch at the IHES, where it was credited, wrongly, to Napoleon, and found a proof by moving to this group.\footnote{See A. Connes, A new proof of Morley's theorem. Les relations entre les mathématiques et la physique théorique, 43-46, Inst. Hautes Études Sci., Bures-sur-Yvette, 1998.} Its heart is the following statement, our third lemma:
\begin{quote}
{\it Let $K$ be a commutative field, and $f$, $g$, $h$ three elements of its affine group such that $fg$, $gh$ and $hf$ are not translations. If $f^3g^3h^3=1$ and $j=\alpha(fgh)\neq 1$, then
$$
\operatorname{fix}(gh)+j\operatorname{fix}(hf)+j^2\operatorname{fix}(fg)=0.
$$}
\end{quote}
Since $\alpha(f^3g^3h^3)=\alpha(f)^3\alpha(g)^3\alpha(h)^3=j^3$, the relation $f^3g^3h^3=1$ forces $j^3=1$: the number $j$ is a cube root of $1$ other than $1$. The hypothesis on $fg$, $gh$ and $hf$ is needed, for without it the fixed points may not exist.\endnote{For instance, in the integers modulo $7$ the maps $f(x)=2x+1$, $g(x)=4x$ and $h(x)=2x$ satisfy $f^3g^3h^3=1$ and $\alpha(fgh)=16=2\neq 1$, yet $fg(x)=x+1$ has no fixed point, and $gh(x)=8x=x$ leaves every point in place.}

\subsection{The third lemma, by computation}

From here on we need no figure and no new idea, only care: the proof is a computation of a few lines, which can be checked with pencil and paper. Write
$$
f(x)=a_1x+b_1,\qquad g(x)=a_2x+b_2,\qquad h(x)=a_3x+b_3,
$$
so that $j=a_1a_2a_3$. Since $j^3=1$ and $j\neq 1$, the factorization $j^3-1=(j-1)(j^2+j+1)$ gives $1+j+j^2=0$, and therefore, for every $a$,
$$
1+a+a^2=(a-j)(a-j^2).
$$

{\it The relation.} The cube of $\varphi(x)=ax+b$ is $\varphi^3(x)=a^3x+(1+a+a^2)\,b$. Composing the three cubes, $h^3$ acting first, gives $f^3g^3h^3(x)=j^3x+T=x+T$, where
$$
T=(a_1-j)(a_1-j^2)\,b_1+a_1^3(a_2-j)(a_2-j^2)\,b_2+a_1^3a_2^3(a_3-j)(a_3-j^2)\,b_3 .
$$
So the relation $f^3g^3h^3=1$ says exactly that $T=0$.

\medskip

{\it The fixed points.} Since $fg(x)=a_1a_2x+a_1b_2+b_1$ and $1-a_1a_2=1-j/a_3=(a_3-j)/a_3$, and likewise for $gh$ and $hf$,
$$
\operatorname{fix}(fg)=\frac{a_3(a_1b_2+b_1)}{a_3-j},\qquad
\operatorname{fix}(gh)=\frac{a_1(a_2b_3+b_2)}{a_1-j},\qquad
\operatorname{fix}(hf)=\frac{a_2(a_3b_1+b_3)}{a_2-j}.
$$
The hypothesis that $fg$, $gh$ and $hf$ are not translations says precisely that $a_3$, $a_1$ and $a_2$ differ from $j$, so that these denominators are not zero.

\medskip

{\it The comparison.} Let $S=\operatorname{fix}(gh)+j\operatorname{fix}(hf)+j^2\operatorname{fix}(fg)$ and $D=(a_1-j)(a_2-j)(a_3-j)$. Multiply $S$ by $D$ and collect the terms in $b_1$. They come from $\operatorname{fix}(hf)$ and $\operatorname{fix}(fg)$, and they add up to
$$
a_3(a_1-j)\big(ja_2(a_3-j)+j^2(a_2-j)\big)\,b_1=a_3(a_1-j)(ja_2a_3-1)\,b_1=-\frac{a_3}{a_1}(a_1-j)(a_1-j^2)\,b_1,
$$
where we used $j^3=1$, then $ja_2a_3=j^2/a_1$. This is $-a_3/a_1$ times the term in $b_1$ of $T$. The terms in $b_2$ and in $b_3$ behave in the same way,\endnote{The terms in $b_2$ come from $\operatorname{fix}(gh)$ and $\operatorname{fix}(fg)$, and add up to $a_1(a_2-j)\big((a_3-j)+j^2a_3(a_1-j)\big)=ja_1(a_2-j)(ja_1a_3-1)=-\frac{ja_1}{a_2}(a_2-j)(a_2-j^2)$, using $j^3=1$, then $ja_1a_3=j^2/a_2$; since $ja_1/a_2=a_1^2a_3$, this is $-\frac{a_3}{a_1}$ times $a_1^3(a_2-j)(a_2-j^2)$. The terms in $b_3$ come from $\operatorname{fix}(gh)$ and $\operatorname{fix}(hf)$, and add up to $a_2(a_3-j)\big(a_1(a_2-j)+j(a_1-j)\big)=a_2(a_3-j)(a_1a_2-j^2)=-\frac{j^2a_2}{a_3}(a_3-j)(a_3-j^2)$, using $a_1a_2=j/a_3$; since $j^2a_2/a_3=a_1^2a_2^3a_3$, this is $-\frac{a_3}{a_1}$ times $a_1^3a_2^3(a_3-j)(a_3-j^2)$.} so that
$$
D\,S=-\frac{a_3}{a_1}\,T .
$$
If $T=0$, then $S=0$, since $D\neq 0$. This proves the third lemma.

\subsection{Morley's theorem, and more}

Now take for $K$ the complex numbers, and for $f$, $g$, $h$ the rotations about $A$, $B$, $C$ by two thirds of the angles. The second lemma gives $f^3g^3h^3=1$, and the first says that $\operatorname{fix}(gh)$, $\operatorname{fix}(hf)$ and $\operatorname{fix}(fg)$ are the corners $P$, $Q$, $R$ of Morley's triangle. The products $fg$, $gh$, $hf$ turn by $2(A+B)/3$, $2(B+C)/3$, $2(C+A)/3$, which are neither zero nor full turns, so they are not translations. Finally, $fgh$ turns by $2(A+B+C)/3$, and this is where the plane enters: since the angles of a triangle add up to $\pi$,
$$
j=\alpha(fgh)=e^{2\pi i/3}\neq 1,
$$
the turn by a third of a full turn. The third lemma therefore gives
$$
P+jQ+j^2R=0 .
$$
It remains to read this equation. Since $j^2=-1-j$, it says that $P-R=-j\,(Q-R)$, and multiplying by $-j=e^{-\pi i/3}$ turns the plane by $60^\circ$ clockwise. So the segment from $R$ to $P$ is the segment from $R$ to $Q$ turned by $60^\circ$: the two have the same length, which is not zero since $P$ and $R$ lie on two different trisectors from $B$, and they make an angle of $60^\circ$, so the triangle $PQR$ is equilateral. Morley's theorem is proved.

\medskip

Read in both directions, the same computation gives a criterion that we shall use again: three points $a$, $b$, $c$ of the plane, not all equal, are the vertices of an equilateral triangle traversed counterclockwise if and only if
$$
a+jb+j^2c=0,\qquad j=e^{2\pi i/3},
$$
and for the clockwise order $j^2$ takes the place of $j$.

\medskip

What did the third lemma use? Only the four operations and their rules: no distance, no angle, no figure. So it holds in every commutative field, and it says something wherever the field contains a cube root of $1$ other than $1$: not in the real numbers, but in the complex numbers, and in the integers modulo $7$, where $2^3=8$ and $4^3=64$ both leave the remainder $1$ in the division by $7$. More generally, the integers modulo a prime number $p$ contain such a $j$ exactly when $p$ leaves the remainder $1$ in the division by $3$. In these finite fields there are no angles, no distances and no trisectors, and yet Morley's theorem has a version there: whenever three maps $x\mapsto ax+b$ satisfy the hypotheses of the third lemma, their fixed points satisfy the equation that meant ``equilateral'' in the plane.

\medskip

Even in the plane, the algebra knows more than the figure. Turning $f$, $g$ or $h$ by one or two extra thirds of a full turn leaves its cube unchanged. In none of the $27$ choices do $fg$, $gh$ or $hf$ become translations, and $9$ of them make $\alpha(fgh)=1$ (one choice for $h$ for each choice for $f$ and $g$); each of the other $18$ yields an equilateral triangle, as the paper cited above observes, and Morley's triangle is one of them.

\subsection{What the pictures hid}

\begin{figure}[H]
\begin{center}
\includegraphics[scale=0.7]{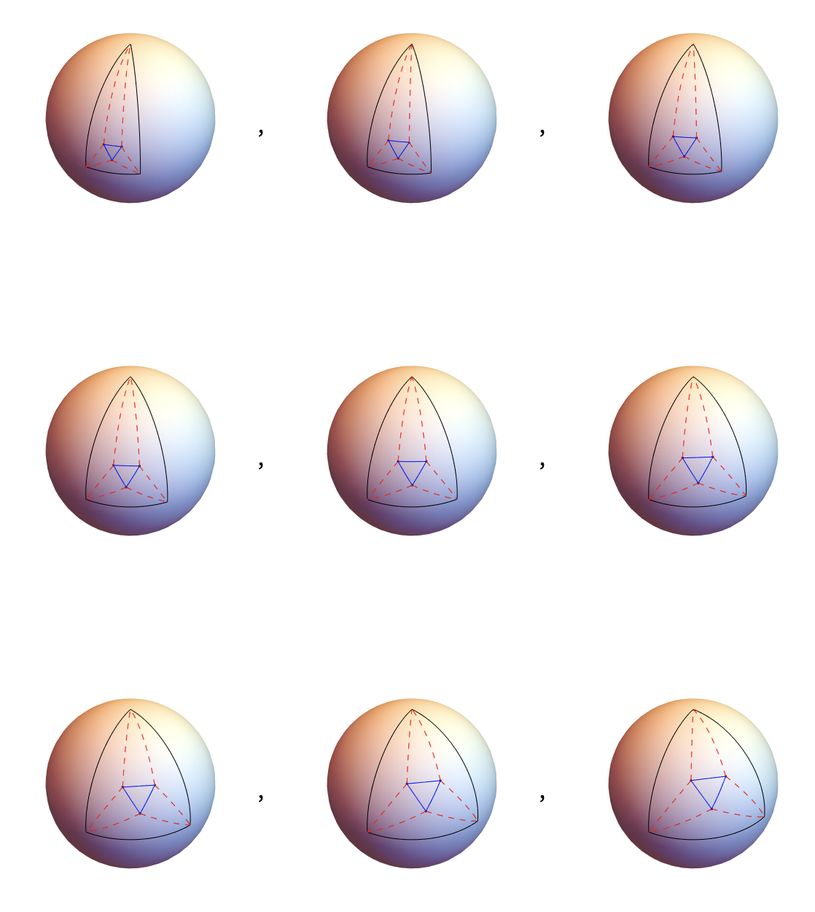}
\end{center}
\caption{Spherical Morley triangles?\label{sphere2}}
\end{figure}

We now keep our promise about the sphere. Figure~\ref{sphere2} draws Morley's construction on a simple family of spherical triangles, each cut out of a sphere of radius $1$ by the equator and two meridians: its base, of length $a$, lies on the equator, and its two other sides are quarter meridians, of length $\pi/2$, which meet the equator at right angles and meet each other at the North Pole at the angle $a$. Every inner triangle looks as equilateral as in the plane, and anyone shown these pictures would conjecture that Morley's theorem holds on the sphere as well. A conjecture is a statement that we believe without having proved it, and a single counterexample is enough to kill it.

\begin{figure}[H]
\begin{center}
\includegraphics[scale=0.7]{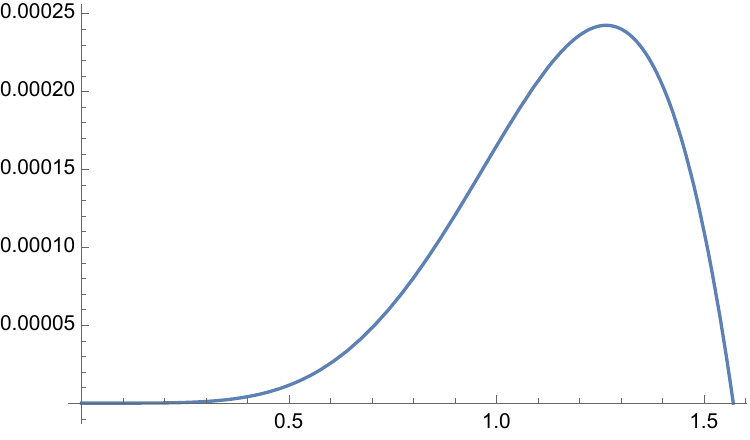}
\end{center}
\caption{The excess $\delta(a)$ of the side nearest the pole over the two other sides, for the triangles of Figure~\ref{sphere2}, as a function of the length $a$ of their side on the equator.\label{sphere3}}
\end{figure}

This conjecture does not survive. For the worst triangle of the family, near $a=1.26$, the side of the inner triangle nearest the pole exceeds its two other sides, which are equal by symmetry, by about $0.00024$. On a sphere the size of the Earth, where the arc from the equator to the pole is about $10\,000$ km, that is about $1.5$ kilometers: invisible in any drawing, yet fatal to the conjecture. Figure~\ref{sphere3} plots this excess $\delta(a)$ for the whole family, with $a$ from $0$ to $\pi/2$, and a computer gives the beginning of its expansion,
$$
\delta(a)=\frac{11 a^5}{23328}-\frac{601 a^7}{1259712}+\frac{267011 a^9}{1088391168}+O\left(a^{11}\right).
$$
In fact $\delta(a)$ is positive for every $a$ between $0$ and $\pi/2$, as an exact formula shows,\endnote{For the triangles of Figure~\ref{sphere2} the corners of Morley's triangle can be found by hand. On the sphere of radius $1$, with the vertices of the base at longitudes $0$ and $a$, the two corners nearest the pole lie at longitudes $a/3$ and $2a/3$ and at the latitude $\varphi$ given by $\tan\varphi=\sqrt{3}\sin(a/3)$, and the third corner lies at longitude $a/2$ and at the latitude $\psi$ given by $\tan\psi=\sin(a/2)/\sqrt{3}$. With $x=\cos(a/3)$, $u$ the side nearest the pole and $v$ either of the other two, one finds
$$
\cos^2 v-\cos^2 u=\frac{(1-x)^3(4x^2-3)(6x+5)}{(4-3x^2)^2(7+3x-4x^3)},
$$
which is positive for $0<a<\pi/2$, since then $\sqrt{3}/2<x<1$. As $u$ and $v$ are less than a right angle, $u$ is longer than $v$.} and it vanishes at $a=\pi/2$, where the triangle has three right angles and is itself equilateral. On the sphere, Morley's theorem is false.

The failure is not complete, though: a search by computer also finds spherical triangles that are not equilateral and whose Morley triangle is, such as an isosceles triangle with base angles of $1.6$ radians (about $91.7^\circ$) and an apex angle of about $0.3339$ radians (about $19.1^\circ$). Such special triangles cannot save a theorem about every triangle.

\medskip

So the pictures fooled us, and the numbers say why: the excess never reaches a thousandth of the sides of the inner triangle, and for the narrow triangles of the family it is smaller still, since its expansion begins only with $a^5$. What the pictures could not show, the algebra explains: the proof used two features of the plane, angles of a triangle that add up to $\pi$ and angles of turn that add up under composition, and the sphere has neither. Pictures are indispensable for finding what to prove; whether it is true, only a proof, or a computation, can tell.

\section{The hyperbolic plane, curvature, and a conjecture}

\begin{quote}{\it  ``Geometry is the art of correct reasoning from incorrectly drawn figures."}\\
― Henri Poincar\'e
\end{quote}

So far we have checked that Morley's theorem is true for  Euclidean triangles but   fails for spherical triangles. There is a deep theorem in Riemannian geometry that says there are only three types of simply connected,  complete Riemannian surfaces of constant curvature\endnote{A topological space is called {\it simply connected} if it is path connected and any closed loop in the space can be continuously deformed to a point. In the chapter on Riemann we explain some of the key concepts  of Riemannian geometry including the {\it curvature}. A Riemannian space is called {\it complete} if any geodesic in the space can be continued indefinitely. Equivalently, if it is complete as a metric space. }: the Euclidean plane where the curvature is zero, the sphere, which has a positive constant curvature,  and the hyperbolic plane which has a constant negative curvature,  usually fixed at  $ -1$.  So it is tempting to see if Morley's theorem holds in  the hyperbolic plane or not.  There are several models of the hyperbolic plane. We shall work within the {\it Poincar\'e disk model.}

\begin{figure}[H]
\begin{center}
\includegraphics[scale=.22]{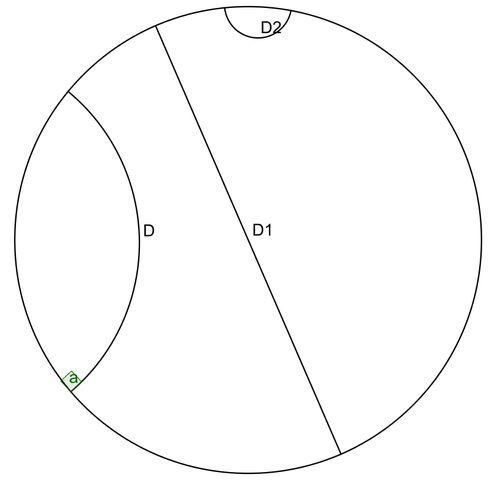}
\end{center}
\caption{Poincar\'e disk  with three straight lines (Wikipedia).}
\end{figure}

In this model the {\it points}  form the interior of the unit disk in the Euclidean plane, excluding the boundary circle. The {\it  lines}   are either straight lines through the center or circles orthogonal to the boundary circle. One can check that any two distinct points are connected by a unique  line. In fact all axioms of Euclidean geometry hold in this new geometry except the {\it parallel postulate}, regarding  which  it is  easy to see that through  any point outside a given  line infinitely many parallel lines pass.  
Like in spherical geometry, the angles in this geometry are  the same as the Euclidean angles. Distances are however different. As we approach  the boundary,  lengths  get  far bigger  than their Euclidean analogues,  while near  the center  they are about twice the Euclidean lengths.
Another feature of the hyperbolic geometry is that the sum of interior angles of any triangle is less than  $\pi$. In fact the difference is proportional to the hyperbolic area of the triangle.

\medskip

\begin{figure}[H]
\begin{center}
\includegraphics[scale=.2]{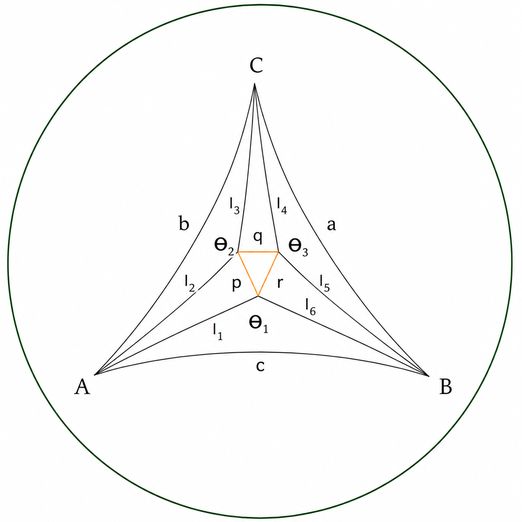}
\end{center}
\caption{A hyperbolic Morley triangle.}\label{hypMorley}
\end{figure}

So we set out to see if Morley's theorem is true in hyperbolic geometry or not.  There is no need to reproduce the calculations here. Formulas are indeed quite complicated, but one of the main points  is that in hyperbolic geometry, like in the spherical geometry, knowing the three angles of a triangle will  determine  its lengths. In other words similar triangles are in fact congruent to each other. As a result, photography becomes impossible in this 
hyperbolic world, except for capturing images at their actual size!
Anyhow,  we pick three angles $A, B, C$ such that $A+B+C < \pi$ and start to calculate.  Here is one among several formulas that will eventually give the lengths $p, q, r$ of a Morley triangle in terms of $A, B, C$. We can then plot the difference between $p$ and $q$, all with the aid of a computer of course.  In these formulas $l_1,\dots,l_6$ are the lengths of the six segments shown in Figure~\ref{hypMorley}.

\begin{align*}
    p &= \arccosh\left(\cosh(l_1)\cosh(l_2) - \sinh(l_1)\sinh(l_2)\cos\left(\frac{A}{3}\right)\right)\\
    q &= \arccosh\left(\cosh(l_3)\cosh(l_4) - \sinh(l_3)\sinh(l_4)\cos\left(\frac{C}{3}\right)\right)\\
    r &= \arccosh\left(\cosh(l_5)\cosh(l_6) - \sinh(l_5)\sinh(l_6)\cos\left(\frac{B}{3}\right)\right)
\end{align*}

\begin{figure}[H]
\begin{center}
\includegraphics[scale=.2]{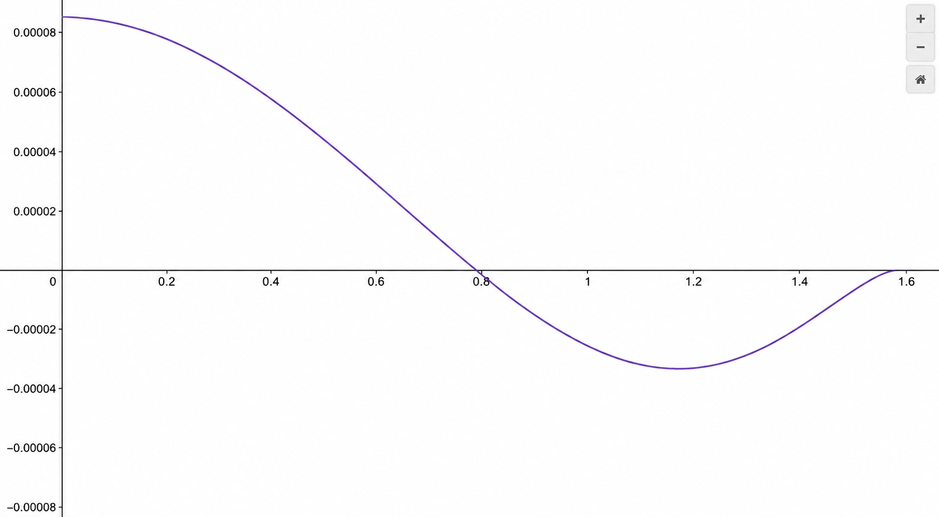}
\end{center}
\caption{Difference $p-q$ of the lengths in the hyperbolic case, for $A=B=\pi/4$, as a function of $C\in(0,\pi/2)$.}
\end{figure}

Again, the above plot shows that  Morley's theorem fails in hyperbolic geometry.  So now it is tempting to go beyond the constant curvature case and see what happens for a general two-dimensional geometry which will have its curvature changing from point to point. This  is part of the practice of mathematics. To generalize and try to answer the question in a more  general form, if not the most general.  The first question is:  what do we mean by a triangle   on a surface? Well, we take three points on a surface and connect them by  geodesic curves, more precisely  curves of shortest distance. We may have to choose the points not far apart so that  a unique geodesic exists between  the vertices. Now we can ask whether  Morley's theorem holds for our triangle.
Here is what we think  should be true in general: Morley's theorem holds for all small enough triangles on a surface if and only if the surface is flat, that is, its curvature is zero at all points. The Euclidean plane and cylinders are flat surfaces. It is   of course easy to see that if the surface is flat then Morley's theorem is true.

\medskip

This conjecture did not remain open for long. In December 2026, while this book was being completed, the AI model GPT Astra of OpenAI gave us a proof of it, which shows more: one family of right triangles at each point already detects the curvature. Let $x$ be a point of a surface with Gaussian curvature $K$, let $e_1,e_2$ be two orthogonal unit vectors at $x$, and let $ABC$ be the geodesic triangle with its right angle at $C=x$ whose two legs, of length $t$, start in the directions $e_1$ and $e_2$. With the notation $p,q,r$ used above for the hyperbolic plane, $q$ being the side of the Morley triangle nearest to $C$, one has
\begin{equation}\label{morleycurv}
p(t)-q(t)=\frac{\sqrt6}{96}\,(2-\sqrt3)^4\,K(x)\,t^3+O(t^4),
\end{equation}
and the same holds for $r(t)-q(t)$. If the Morley triangles of all small triangles are equilateral, the left-hand side vanishes, so that $K(x)=0$ at every point: the surface is flat, and the conjecture is proved.\endnote{Here is the proof, adapted from the one of GPT Astra. Fix $x$, the orthonormal pair $e_1,e_2$ in the tangent plane at $x$, and put $C=x$, $A=\exp_x(te_1)$, $B=\exp_x(te_2)$. Identify the tangent plane with $\R^2$ and, on the disk of radius $3$, put $F_t(y)=\exp_x(ty)$ and $g_t=t^{-2}F_t^*g$; the vertices become $0,e_1,e_2$ and all lengths are divided by $t$. In normal coordinates the coefficients of $g_t$ are $g_{ij}(ty)$, so that $g_t$ is smooth in $(t,y)$ including $t=0$, where it is the Euclidean metric $g_0$. In geodesic polar coordinates the metric is $d\rho^2+J^2d\theta^2$, where $J''+KJ=0$, $J(0)=0$, $J'(0)=1$ along each radial geodesic, so that $J=\rho-K(x)\rho^3/6+O(\rho^4)$. Substituting $\rho=t|y|$ and using $|y|^2d\theta=y_1dy_2-y_2dy_1$ gives
$$
g_t=g_0+K(x)\,t^2H+t^3E_t,\qquad H=-\tfrac13\,(y_1\,dy_2-y_2\,dy_1)^2,
$$
with $E_t$ smooth in $(t,y)$. For a smooth finite-dimensional family of metrics near $g_0$, the geodesics joining the fixed vertices $0,e_1,e_2$, the trisectors, their intersections and the lengths of the sides of the Morley triangle depend smoothly on the parameters, by the implicit function theorem, since in the Euclidean plane all the intersections involved are transverse. Let $\mathcal D(h)=p-q$ for the triangle with vertices $0,e_1,e_2$ and the metric $h$; Morley's theorem gives $\mathcal D(g_0)=0$. Taylor's formula applied to $\mathcal D(g_0+uH+vE_t)$ in $(u,v)$ at $(0,0)$, $t$ being a third parameter of the family so that the remainder is uniform in $t$, gives with $u=K(x)t^2$ and $v=t^3$
$$
p(t)-q(t)=t\,\mathcal D(g_t)=c\,K(x)\,t^3+O(t^4),\qquad c=\frac{d}{du}\mathcal D(g_0+uH)\Big|_{u=0}.
$$
The constant $c$ is the same for every surface, so it can be computed on the sphere of radius one, where $K=1$. Put $C$ at the North Pole and project centrally onto the tangent plane there: great circles become straight lines, and the inverse map is $(X,Y)\mapsto(X,Y,1)/\sqrt{1+X^2+Y^2}$. The projected vertices are $C=(0,0)$, $A=(s,0)$, $B=(0,s)$ with $s=\tan t$. Put $L=\sqrt{1+s^2}$. The metric at $A$ is $L^{-4}dX^2+L^{-2}dY^2$, so that a ray from $A$ into the triangle with slope $-m$, $m>0$, makes the angle $\arctan(Lm)$ with $AC$; in particular the angle at $A$ is $\arctan L$. Put $\sigma=\sqrt3$, $\lambda=2-\sigma=\tan(\pi/12)$ and $\alpha=\frac13\arctan L$. Angles at $C$ are preserved by the projection, and one finds the corners of the Morley triangle
$$
Q=(\sigma b,b),\quad P=(b,\sigma b),\quad R=(w,w),\qquad b=\frac{s}{\sigma+L\cot\alpha},\quad w=\frac{s}{1+L\cot 2\alpha}.
$$
With $k=b^2$ and $T=w/b$, the expansions $\alpha=\frac{\pi}{12}+\frac{s^2}{12}+O(s^4)$ and $L\tan\alpha=\lambda+\frac{5\lambda}{6}s^2+O(s^4)$ give
$$
k=\frac{\lambda}{8}\,t^2+O(t^4),\qquad T=2+\frac{10}{3}(\sigma-1)k+O(k^2).
$$
Taking scalar products of the corresponding unit vectors of the sphere,
$$
\cos q=\frac{1+2\sigma k}{1+4k},\qquad \cos p=\frac{1+(\sigma+1)Tk}{\sqrt{(1+4k)(1+2T^2k)}},
$$
and expanding, one finds $\sin(p+q)\sin(p-q)=\cos^2q-\cos^2p=\frac{\sigma\lambda^5}{48}t^4+O(t^6)$. Since $q/t$ and $p/t$ tend to $\lambda/\sqrt2$, one gets $c=\frac{\sigma\lambda^5}{48\sqrt2\,\lambda}=\frac{\sqrt6}{96}(2-\sqrt3)^4$. Conversely, a flat surface is locally isometric to the Euclidean plane, where Morley's theorem holds.} The constant is about $0.000131527$, and relative to the sides of the Morley triangle the defect is about $0.0007\,K(x)\,t^2$, which explains why no drawing could ever show it, as we saw on the sphere. For small triangles of this family the side nearest to the right angle is the shortest of the three where the curvature is positive, and the longest where it is negative.

The idea of the proof is a classical one, but it had to be found and carried out. Look at a very small triangle through a magnifying glass of power $1/t$: the surface becomes a plane, where Morley's theorem holds, and the first trace of the geometry of the surface is a correction of order $t^2$ to the metric, proportional to the curvature $K(x)$ and of a universal shape. To first order, the defect of the Morley triangle is therefore $K(x)$ times a universal constant, and this constant can be computed once and for all on the simplest curved surface, the sphere. There, central projection onto a tangent plane turns the great circles into straight lines, and the computation becomes elementary, if delicate, plane geometry. We checked the proof in two independent ways: it was read line by line by another AI system, Anthropic's Claude, which found no error and only two small gaps that are easily filled, and the expansion \eqref{morleycurv} was confirmed by numerical computations on the sphere, on the hyperbolic plane and on surfaces whose curvature varies from point to point.

\medskip

{\bf Theorem.} {\it Up to isometry, the Euclidean plane is the only complete, simply connected Riemannian surface for which Morley's theorem holds.}

\medskip

It is enough to ask that Morley's theorem hold for all small enough triangles: by \eqref{morleycurv} the curvature then vanishes at every point, and by a classical theorem of Killing and Hopf the Euclidean plane is, up to isometry, the only complete, simply connected surface whose curvature is zero at all points. Both hypotheses are needed. An open disk in the plane is flat and simply connected, but not complete. An infinite cylinder and a flat torus are complete, but not simply connected, and on them Morley's theorem still holds for every triangle that bounds a disk;\endnote{A flat cylinder or torus is the quotient of the Euclidean plane by a group $\Lambda$ of translations, generated by one vector or by two independent vectors, and the distance between the images of two points $x$, $y$ of the plane is the smallest of the lengths $|x-y-\ell|$, $\ell\in\Lambda$. A triangle that bounds a disk is the image of a triangle $T$ of the plane on which the quotient map is one to one, so that its angles, its trisectors, drawn inside the triangle, and its Morley points are the images of those of $T$. Since the sides are shortest paths, the difference $v$ of two vertices of $T$ satisfies $|v|\le|v-\ell|$, that is $2\langle v,\ell\rangle\le|\ell|^2$, for all $\ell\in\Lambda$. The vectors $v$ with this property form a convex set $V$, symmetric about the origin. The differences $x-y$ of two points of $T$ fill the hexagon whose corners are the six differences of two vertices, so they all belong to $V$: between two points of $T$, the distance on the surface is the distance in the plane. In particular the Morley triangle of $T$, equilateral in the plane, is equilateral on the surface.} the other triangles go around the surface and enclose no region, so that Morley's construction has no meaning for them.

\medskip

This episode gives a glimpse of how mathematics may evolve. The conjecture came from pictures, from computations by hand and by computer, and from the wish to understand why Morley's theorem fails on the sphere and in the hyperbolic plane; all this is the traditional practice of mathematics, which we described in the previous sections. The proof was then found by a machine, shortly after the first version of this book was made public. It uses classical tools, a clean reduction followed by a long and error-prone computation, in which our checks found no error. Such tasks are precisely those where the technical power of AI is already considerable. Two things did not change. A proof found by a machine must be checked, with the same care as a proof found by a person, and here independent readings and computations played the role of the referee. And the questions, the feeling that a statement is worth proving, and the understanding of what a proof means, remain ours: the expansion \eqref{morleycurv} is valuable because it tells us that Morley's theorem is a theorem about flatness, measuring curvature by the defect of an equilateral triangle.

\medskip

\section{Napoleon's theorem}

Another theorem about triangles bears the name of Napoleon; we return below to the history of this name. The theorem states that when equilateral triangles are constructed externally on the sides of any arbitrary triangle, the centers of these three equilateral triangles form an equilateral triangle.

\begin{figure}[H]
\begin{center}
\includegraphics[scale=0.6]{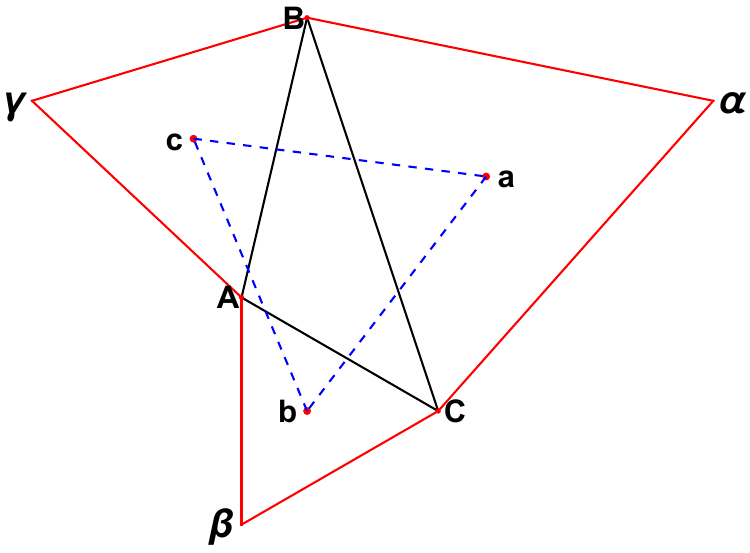}
\end{center}
\caption{Napoleon's theorem.}\label{napo}
\end{figure}

We urge the reader to find the proof using only the above characterization   of equilateral triangles using cubic roots of unity. It gives, with the notations of the above Figure, that the complex numbers encoding the centers of the three external equilateral triangles are, up to a common factor of $\frac 13$,  \begin{small}
$$
c=\gamma+A+B=(1-j)A+(1-j^2)B, \  \  b=\beta+C+A=(1-j)C+(1-j^2)A, \  \   a=\alpha+B+C=(1-j)B+(1-j^2)C
$$ 
\end{small}%
and the task is to show that the above characterization of vertices of equilateral triangles works, \ie that $a+ jc+j^2b=0$. This is a simple algebraic exercise, using only $j^3=1$.

\medskip 

The earliest appearances of the theorem that we know of do not mention Napoleon. It was among the questions proposed in October 1820 to the candidates for the gold medal of the University of Dublin, for equilateral triangles built outward and then inward, and in 1825 William Rutherford posed it as a question in {\it The Ladies' Diary}, an almanac published in London, whose next issue printed proofs sent in by several readers. By 1867 the name was attached to the result: the article ``Triangle'' of {\it Chambers's Encyclopaedia} presents it as ``known as Napoleon's problem''.\endnote{The Dublin questions are numbers 10 and 11 of the geometry paper of October 1820, printed in {\it Dublin Problems}, London, G. and W.~B. Whittaker, 1823, pp.~125--126. Rutherford's question, number 1439, is on p.~47 of {\it The Ladies' Diary} for 1825, and the proofs are in the issue for 1826, pp.~38--39; the question is quoted in full, and the proofs described, in B.~Gr\"unbaum, {\it Is Napoleon's theorem really Napoleon's theorem?}, Amer. Math. Monthly 119 (2012), 495--501. The encyclopedia is {\it Chambers's Encyclopaedia}, vol.~IX, London and Edinburgh, W. and R. Chambers, 1867, p.~538.}

\medskip 

The earliest known source for the story that Napoleon proposed the theorem to Lagrange is a remark in parentheses in the Italian geometry textbook of Aureliano Faifofer (1843--1909): ``theorem proposed for demonstration by Napoleon to Lagrange''. B.~Gr\"unbaum, who checked it in the edition of 1911, could not be sure that earlier editions lacked it.\endnote{Faifofer's remark accompanies exercise 494 of his {\it Elementi di geometria}, seventeenth edition, Venice, 1911, p.~186; see Gr\"unbaum, p.~497.} Napoleon maintained fairly close relations with many mathematicians of his time, and in 1797 he discussed with several of them Mascheroni's constructions with compasses alone, but no evidence connecting him with this theorem has come to light. The name has stuck all the same, although the attribution has long been doubted: H.~S.~M. Coxeter and S.~L. Greitzer, in their {\it Geometry Revisited} (1967), report that the theorem has been attributed to Napoleon, and judge that he was as unlikely to know enough geometry for it as to know enough English to compose the palindrome ``ABLE WAS I ERE I SAW ELBA''.\endnote{H.~S.~M. Coxeter and S.~L. Greitzer, {\it Geometry Revisited}, New York, Random House, 1967, p.~63. F.~Schmidt criticized their judgment as a misreading of a statement made by Laplace in 1797 (see Gr\"unbaum, p.~498).}

\section{The universality of mathematical language}\label{Universality}

\begin{quote}
{\it ``Philosophy is written in this immense book which lies always open before our eyes (I mean the universe) [\dots]. It is written in mathematical language, and the characters are triangles, circles and other geometric figures [\dots].''}\\
--- Galileo Galilei\endnote{Galileo Galilei, {\it Il Saggiatore}, Rome, 1623; in {\it Le Opere di Galileo Galilei}, national edition directed by Antonio Favaro, vol.~VI, Florence, Barb\`era, 1896, p.~232. Our translation.}
\end{quote}

Morley's theorem holds for every triangle of the plane and has a version in the integers modulo $7$; Napoleon's theorem stays true whatever name we give it. Neither owes anything to the place, the time or the person behind it. In this sense mathematical language is universal, and this section argues for two claims: a mind with no word in common with us could learn it from scratch, and nature itself writes in it.

\medskip

\begin{figure}[H]
\begin{center}
\includegraphics[scale=0.05]{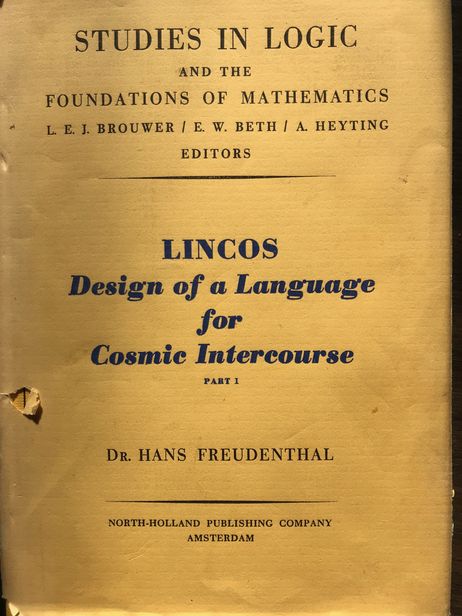}
\end{center}
\caption{The cover of Hans Freudenthal's ``Lincos'' (1960).}\label{LincosCover}
\end{figure}

The first claim was put to work by the mathematician Hans Freudenthal (1905-1990), whose book ``Lincos: Design of a Language for Cosmic Intercourse'' (1960) builds a language for radio messages to other worlds (Figure~\ref{LincosCover}). The receiver knows none of our words, so each sign must explain itself through examples; numbers can be shown, as trains of pulses separated by pauses. A new sign that arrives between five pulses and three,
$$
\bullet\ \bullet\ \bullet\ \bullet\ \bullet\qquad > \qquad \bullet\ \bullet\ \bullet
$$
and then between other pairs in which the first train is always the longer, while other signs stand between equal trains and between a shorter and a longer one, leaves little doubt that it means ``greater than''. From arithmetic and logic Freudenthal goes on to time, conversation, space and motion. Mathematics can thus be taught by showing instead of telling, and the rest of a language built on it.

\begin{figure}[H]
\centering
\begin{minipage}[b]{0.45\textwidth}
\centering
\includegraphics[scale=0.40]{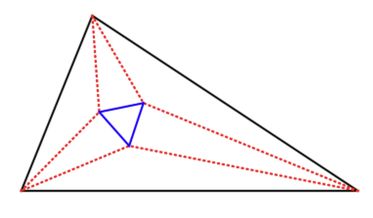}
\caption{The message, Morley's theorem on one triangle.}\label{MorleyMessage}
\end{minipage}
\hfill
\begin{minipage}[b]{0.45\textwidth}
\centering
\includegraphics[scale=0.40]{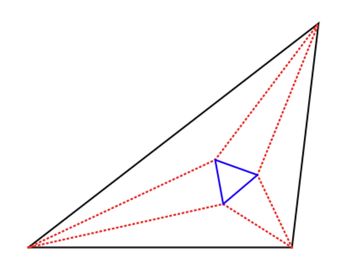}
\caption{A reply, the same construction on a triangle of another shape.}\label{MorleyReply}
\end{minipage}
\end{figure}

A lesson travels one way: how would we know that it had been understood? Morley's theorem suggests a test. Suppose we sent the drawing of Figure~\ref{MorleyMessage}, the theorem of Figure~\ref{MorleyFig} on one particular triangle. A copy coming back would prove nothing: it answers the marks, not what they stand for, like the pupil at the start of this chapter who circled the $x$. The drawing of Figure~\ref{MorleyReply} would tell us much more: a triangle of another shape, with its own trisectors and its own equilateral triangle. Its sender has read our triangle as standing for others, as a letter stands for any number, and carried out our construction on a new one. One drawing cannot prove that our message was read as a theorem about every triangle, but it would be strong evidence.

\begin{figure}[H]
\begin{center}
\includegraphics[scale=0.6]{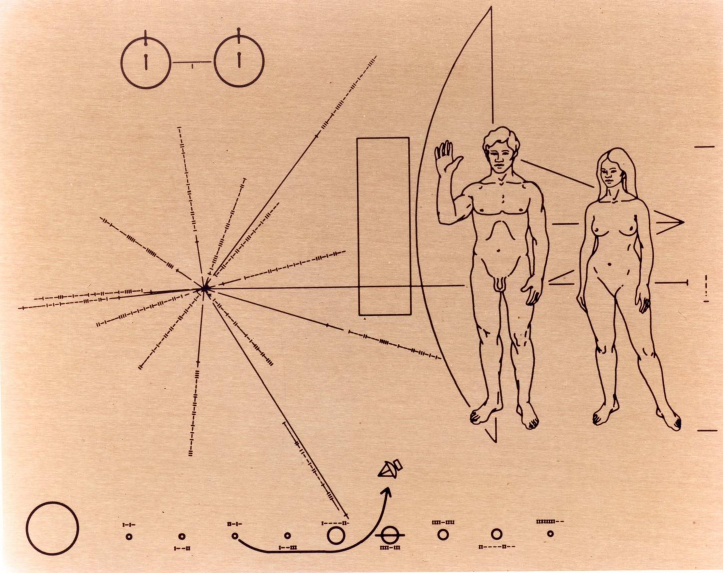}
\end{center}
\caption{The plaque placed aboard Pioneer 10, launched in 1972 on its mission to Jupiter, and aboard Pioneer 11, in case either spacecraft is intercepted by intelligent extraterrestrial life. At the top left, the hyperfine transition of hydrogen: frequency about 1420.405~MHz, period about 0.704~ns, wavelength about 21.1~cm. Source: Wikipedia.}\label{PioneerPlaque}
\end{figure}

Such pictures have in fact left the Earth: each of the two Pioneer spacecraft, launched in 1972 and 1973, carries the plaque of Figure~\ref{PioneerPlaque}. Its authors needed units of length and time that a reader from another star would share, and took both from hydrogen, the most abundant element in the Universe. When the electron of a hydrogen atom flips its spin and the atom drops to the lower of two nearly equal energies, it emits a radio wave about $21$ centimeters long, whose oscillations each last about $0.7$ billionths of a second. The drawing at the top left stands for this transition. These units give the periods of the fourteen pulsars that locate the Sun, and the height of the woman, $8$ units or about $1.68$ meters.

\begin{figure}[H]
\centering
\begin{minipage}[b]{0.38\textwidth}
\centering
\includegraphics[width=\linewidth]{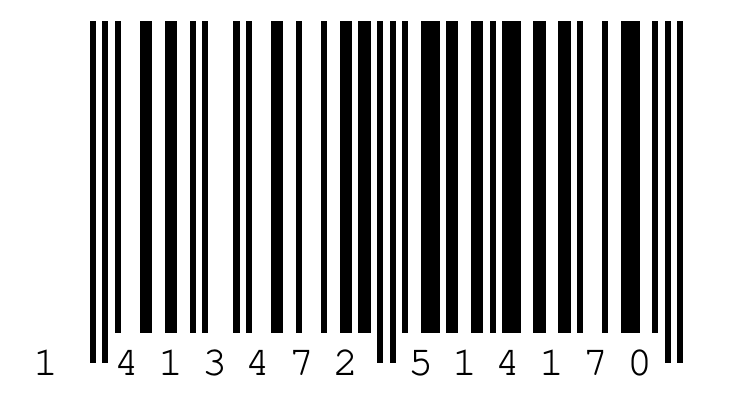}
\caption{A shop barcode. This one encodes $14.1347251417$, the first digits of the imaginary part of the first nontrivial zero of the Riemann zeta function.}\label{ShopBarcode}
\end{minipage}
\hfill
\begin{minipage}[b]{0.56\textwidth}
\centering
\includegraphics[width=\linewidth]{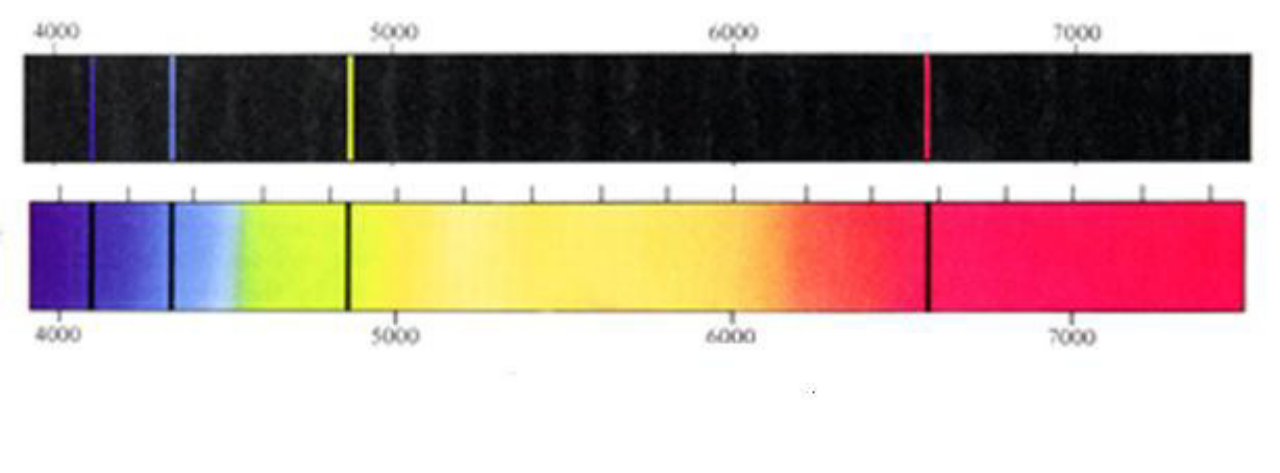}
\caption{The barcode of hydrogen in visible light: bright lines where the gas emits light (top), dark lines where it absorbs light (bottom). Wavelengths in units of $10^{-10}$ meter.}\label{HydrogenBarcode}
\end{minipage}
\end{figure}

The plaque thus counts on a fact of nature: hydrogen, like every other element, emits and absorbs the same lines everywhere. Each element has its own set, bright when the hot gas glows and dark when a cooler layer of it absorbs light, and the set identifies the element as a barcode identifies a product in a shop (Figures~\ref{ShopBarcode} and~\ref{HydrogenBarcode}). Two facts show how far ``everywhere'' reaches. A line seen in the Sun in 1868 matched no element known on Earth and announced helium, which was isolated here only in 1895 (Chapter~\ref{Spectrum} tells the history of these lines). And light that left a distant galaxy billions of years ago still carries the lines of hydrogen, all stretched by one factor, which grows with the distance of the galaxy: this showed that the Universe is expanding.

Yet a shop's code is a convention, while the lines of an element obey a law. In 1885 Johann Balmer found that the four visible lines of hydrogen (Figure~\ref{HydrogenBarcode}) have the wavelengths
$$
\lambda=\frac{n^2}{n^2-4}\,L,\qquad n=3,4,5,6,
$$
for a single length $L$ (Section~\ref{BFRR}). A stretch by one factor changes $L$ and leaves the fractions $n^2/(n^2-4)$ alone, so distant hydrogen is still recognized. Quantum mechanics (Heisenberg and Schr\"odinger, 1925 and 1926) explained the law. Each line marks a jump between two energy levels of the atom, a much simpler list than the lines, and these levels belong to the spectrum, in Hilbert's mathematical sense, of an operator. To a first approximation the levels of hydrogen are $E_n=-C/n^2$, and a jump from level $n$ down to level $2$ gives a line of wavelength $\lambda$ with
$$
\frac{hc}{\lambda}=E_n-E_2=C\left(\frac14-\frac1{n^2}\right),
$$
where $h$ is Planck's constant and $c$ the speed of light: this is Balmer's formula, with $L=4hc/C$. Finer effects split them slightly, giving among others the plaque's $21$-centimeter line.

\medskip

We say that nature writes, and not only that it speaks, because its lines last and travel: anyone who knows the alphabet can read them far away and long afterward. So the two halves of our claim meet: the language of Freudenthal's pulses and of the Morley test is the one in which hydrogen writes its lines. Even the shop barcode of Figure~\ref{ShopBarcode} is less of a joke than it looks. Its digits begin the imaginary part of the first nontrivial zero of the Riemann zeta function, and in Chapter~\ref{RH} these zeros, which govern the distribution of the prime numbers, appear in their turn as the dark lines of an absorption spectrum (Section~\ref{absorp}).

\section{The evolution of mathematical language}

We said at the start of this chapter that the language of mathematics keeps moving. This section shows how far such a movement can reach: on an example small enough to be checked by hand, we shall see a change of language alter what it means for a statement to be true.

\medskip

Mathematical language is tricky to handle and the main difficulty at the beginning is to acquire a mental picture of abstract concepts. To begin with, one should have a mental picture of what a {\it set} is. What does it mean, in Cantor's words, to ``put together a collection of objects of thought that are quite distinct from each other and consider them as elements of a set $M$"? What does the set $\N$ of natural numbers  represent for you, for instance? Or the set $\R$ of real numbers? In both cases you can name elements of these sets, like the integer 137, or the real number $\pi$. But to create a mental picture of $\N$ or $\R$ it is better to ask yourself a question and think about it without immediately looking for the solution on the Internet or in books, but by just thinking about  it. In fact the more time one spends before understanding, the deeper the inscription of the mental image will be in the brain. The difficulty is to write, not on a piece of paper, but in one's brain and this can only be done by struggling with relevant questions. Here is a  simple question: ``why are there more elements in $\R$ than in $\N$?" The point is to understand the distinction between the ``discrete" like $\N$ and the ``continuous" like $\R$. We shall come back to this point in Chapter~\ref{ChapRiem}, discussing Riemann and Cantor, and you will learn that it was Cantor who first gave the precise answer, but this historical information should not discourage you from trying to think for yourself!

\medskip

To understand the question you need to know what a map $f$ from a set $X$ to another set $Y$ is. It is simply a matter of associating to any element $x$ of $X$ an element $f(x)$ of $Y$. For example, we can associate to each non-zero  natural number  $n$ its inverse $1/n$ which is a real number, thus obtaining a {\it map} from $\N^\times$ to $\R$, where $\N^\times$ denotes the set of non-zero natural numbers. In general a map $f : \N\to \R$ will let us choose the value of $f(n)$ for any natural number $n$.
To show that there are more elements in $\R$ than in $\N$ is to show that whatever the map $f : \N\to \R$ there will be a real number that ``escapes", which is not one of the $f(n)$. If one asks oneself the question of proving this and if one thinks about it on one's own, then one has a chance of creating a mental picture of $\N$  and $\R$.

\medskip

\begin{figure}[H]
\begin{center}
\includegraphics[scale=0.5]{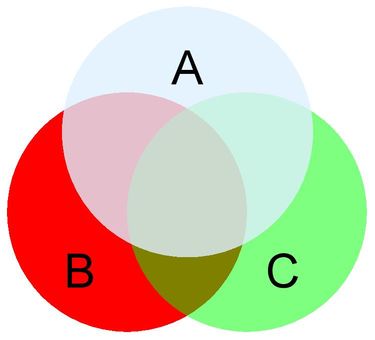}
\end{center}
\caption{A Venn diagram of three sets (the shading is not the answer to the exercise).}\label{Venn}
\end{figure}

Pictures help to form such mental images, but they must be read with care. In a Venn diagram (Figure~\ref{Venn}), sets are drawn as disks, and the elements that two sets share as the overlap of their disks. If every element common to $A$ and $B$ belongs to $C$, that is, if $A\cap B\subseteq C$, the part of the overlap of $A$ and $B$ that lies outside $C$ holds no element, and a common convention marks this by shading it. The region itself is as real as any other, with its area and its shape: what is empty is the set of the elements it would hold. Another hypothesis would shade another region, or several, whereas there is only one empty set, contained in every set and drawn nowhere. One of us once saw an exercise of this kind, from the 1970s, when set theory was taught with such pictures; adapted to our hypothesis, it asked pupils to shade the region corresponding to the empty set. The shading follows the convention; the wording does not, for it speaks as if the empty set had a region of its own in the picture, which spoils the right mental image of it: there is a language to learn, not only pictures.

Set theory played a key role in the first half of the  twentieth  century in specifying, as the object of study in mathematics,  sets endowed with an additional structure. Such a structure can even give interesting information about the set itself, as can be seen (as we shall discuss in Chapter~\ref{ChapRiem}) using the ``Lebesgue measure" structure on $\R$, which allows us to measure lengths, or in the ``topology" of $\R$. It is this latter structure that allows us to decide whether a subset of $\R$ is closed: A subset $F$ of $\R$ is ``closed" when one cannot exit from it, more precisely when any point that is not in $F$ is at a non-zero distance from $F$. In fact the abstract definition of a ``topological space" is simply a set $X$ endowed with a class of subsets of $X$, called ``open", satisfying certain natural axioms like the following: the union of any collection of open sets is open, and the intersection of a  finite collection of opens is again open. For $\R$, the opens are the subsets that are unions of intervals $(a,b) =\{ x\mid a<x<b\}$. In order to understand this, we must, as always, ask ourselves questions, and here the question is to  see why the closed subsets of $\R$  are exactly the complements of the opens (the terminology is that if $Y$ is a subset of $X$, its ``complement" is the set of elements of $X$ that are not in $Y$). We shall need the open sets again in a moment.

\medskip

In the second half of the twentieth century, another language grew on top of the language of sets and gradually took over much of its role: the language of {\it categories}, in which an object is known less by the elements it contains than by its relations to other objects, through maps. This may look like mere bookkeeping; the toposes of Alexandre Grothendieck will show that it is much more.

\medskip

What, then, is a category? If we step back and look at the activity of  mathematicians  from a broader perspective, as a careful observer might do, we see that in fact they use in  their  work not the specific, concrete character of sets, but that they mostly
manipulate objects, namely sets, and morphisms between these objects, i.e. maps from  one set  to  another. Thus, sets form
what is called a ``category", and in fact the category of sets is a prototype for categories without extra structures. What makes them a category is that two maps can be composed, one applied after the other, when the first lands where the second starts; in general, a category is made of objects, of arrows between them, and of a composition of arrows that obeys the same rules as the composition of maps.

\medskip

So a category is what we see from above when we look at how we manipulate the sets without worrying about what they really are.  This category of sets  satisfies  a number of particular properties that allow mathematicians to work. For example, it has what is called a final object: the set with one element, which we denote by $1$. The particular property that characterizes it, up to  a unique  isomorphism,  is that for any other set $X$ there is a unique  map from $X$ to  $1$. In the other direction, a map from $1$ to $X$ is simply the choice of one element of $X$. We can list the particular properties of the category of sets. At first sight this may seem a futile and uninteresting exercise, but in fact one soon realizes that it allows one to exhibit other categories which are not the same as the category of sets, but in which most of the working conditions of the mathematician remain satisfied.

\medskip

Toposes are such categories. Grothendieck introduced them together with a general construction of categories of ``variable sets", of sets depending on parameters. The first step was the invention of sheaves by the French mathematician Jean Leray (1906-1998). In the modern formulation, which came later, a sheaf of sets on a topological space $X$ is a family of sets $E(x)$ depending on the points $x\in X$, and the subtlety is to use the topology of $X$ to express the coherence of the family of sets $E(x)$ when $x$ varies in $X$.\endnote{A {\it sheaf of sets} on a topological space \( X \) is a contravariant functor \( \mathcal{F} \) from the category of open subsets of \( X \), denoted \( \text{Open}(X) \), to the category of sets \( \textbf{Set} \), satisfying the following properties:\\
{\it Locality}: If \( \{ U_i \} \) is an open cover of \( U \subseteq X \) and \( s, t \in \mathcal{F}(U) \) satisfy \( s|_{U_i} = t|_{U_i} \) for all \( i \), then \( s = t \).\\
{\it Gluing}: If \( \{ U_i \} \) is an open cover of \( U \subseteq X \) and \( \{ s_i \in \mathcal{F}(U_i) \} \) is a collection of sections such that \( s_i|_{U_i \cap U_j} = s_j|_{U_i \cap U_j} \) for all \( i, j \), then there exists a unique \( s \in \mathcal{F}(U) \) such that \( s|_{U_i} = s_i \) for all \( i \).\\
In terms of the sets \( E(x) \) of the text, \( \mathcal{F}(U) \) is the set of coherent choices of an element of \( E(x) \) for every \( x \) in \( U \).

The {\it category of sheaves of sets on \( X \)}, denoted \( \text{Sh}(X) \), consists of:
\begin{itemize}
  \item {\it Objects}: Sheaves of sets on \( X \).
  \item {\it Morphisms}: Natural transformations between sheaves. A morphism \( \phi: \mathcal{F} \to \mathcal{G} \) is a collection of maps \( \phi_U: \mathcal{F}(U) \to \mathcal{G}(U) \), one for each open set \( U \subseteq X \), such that the following commutativity condition holds:
  \[
  \text{For } V \subseteq U, \quad \phi_V(s|_V) = (\phi_U(s))|_V, \quad \forall s \in \mathcal{F}(U).
  \]
\end{itemize}
The category \( \text{Sh}(X) \) plays a central role in algebraic geometry, topology, and other fields, as it encodes the local-to-global principles fundamental to these areas.}
To give the intuitive idea one can consider the example where the topological space is the line $X=\R$ as above, and think of elements of $X$ as specifying time. Let us then explain what it means that sets $E(t)$ indexed by ``time" form a {\em sheaf of sets}. Its most visible consequence is something very simple: if one takes an element of $E(t)$ at time $t$  it will have existed a little before and will continue to exist a little after. (The definition, in the endnote, also asks that continuations which agree where they overlap glue together, in exactly one way.) And this is remarkable because it gives you the intuitive idea of what a sheaf of sets on $\R$ is and you can have fun relating this notion to the numerous philosophical discussions on what ``the present" is. And in fact, it defines the topology of the line for you: if you know the sheaves of sets, you know which subsets are open, and it's a good exercise to think about it. A hint: if a single thing exists during a set $S$ of times, the sets $E(t)$, with one element for $t$ in $S$ and none otherwise, form a sheaf exactly when $S$ is open, so that the open subsets of the line are the possible lifetimes of a single thing.

\medskip

The sheaves of sets on a topological space $X$, with the maps between them, form a topos.\endnote{There are two notions of topos. A {\it Grothendieck topos} is a category $C$ of sheaves on a site. An  {\it elementary topos} is a category \( \mathcal{C} \) that satisfies the following conditions:
\begin{enumerate}
    \item {\it Finite Limits}: \( \mathcal{C} \) has all finite limits, including a final object and pullbacks.

    \item {\it Exponentials}: \( \mathcal{C} \) is cartesian closed. This means that for any two objects \( X, Y \in \mathcal{C} \), there exists an object \( Y^X \) (called the \textit{exponential object}) such that:
    \[
    \text{Hom}_{\mathcal{C}}(Z, Y^X) \cong \text{Hom}_{\mathcal{C}}(Z \times X, Y),
    \]
    naturally in \( Z \).

    \item {\it Subobject Classifier}: \( \mathcal{C} \) has a subobject classifier, which is an object \( \Omega \) and a morphism \( t: 1 \to \Omega \), where \( 1 \) is the final object, such that for every monomorphism \( i: Y \to X \), there exists a unique morphism \( h: X \to \Omega \) making \( i \) the pullback of \( t \) along \( h \), as in the square of the text.
\end{enumerate}
Every Grothendieck topos is an elementary topos. A topos can be thought of as a \textit{generalized space}, extending the notion of the category of sets. It provides a unifying framework for geometry and logic, where objects are ``generalized spaces," and morphisms are ``generalized functions." Here are some standard examples of toposes:
\begin{itemize}
    \item The category of sets \( \textbf{Set} \) is a topos.
    \item The category of sheaves of sets on a topological space \( X \), denoted \( \text{Sh}(X) \), is a topos.
    \item The category of presheaves \( \text{PSh}(\mathcal{C}) \) on a small category \( \mathcal{C} \) is a topos.
\end{itemize}
The topos of evolutions of the text is of the third kind, for the category \( \mathcal{C} \) with a single object and one arrow for each natural number, composed by addition: the arrow \( n \) acts on an evolution \( (X,T) \) as \( T^n \).}
For the spaces met in practice, those in which two distinct points have disjoint neighborhoods for instance, nothing is lost in this passage: the topos determines the space. We may then forget the space and keep its sheaves, which we handle much as we handle sets, forming unions and products, composing maps, proving statements; only, each of these sets depends on a point of the space, which survives as a parameter that no statement needs to mention.

\medskip

But a topos need not come from a space. One novelty is that with this notion one can make sense of the idea of relations between different points of a space, in other words ``points can now speak to each other", and to illustrate this, one can give the simplest possible example of the topos associated to a (finite) diagram $D$ formed of vertices and oriented arrows. An object of the topos associates to each vertex $v$ of the diagram  a set $E(v)$ and to each arrow a map of sets compatibly with the composition of arrows. With two vertices and one arrow between them, an object is two sets and a map from the first to the second, so that what sits at one vertex is sent to the other. With one vertex and one arrow from it to itself, an object is a set $X$ with a map $T$ from $X$ to $X$, and following the arrow $n$ times means applying $T$ $n$ times. We call this the topos of {\it evolutions}, thinking of $X$ as the possible states of a system and of $T(x)$ as the state that $x$ becomes one unit of time later. It does not come from any topological space.\endnote{In the topos of sheaves on a space \( X \), the subobjects of the final object correspond to the open subsets of \( X \). In the topos of evolutions the final object, a single state at rest, has only two subobjects, the empty one and itself. A space giving this topos would thus have only two open subsets, the empty set and the whole space, and its sheaves would be just sets. But a set that is not empty has an element, that is, receives a map from the final object, whereas the evolution with two states exchanged by \( T \) is not empty and receives no map from the final object, since it has no state at rest.}

\medskip

A map from an evolution $(X,T)$ to an evolution $(X',T')$ is a map $h$ from $X$ to $X'$ that respects them: $h(T(x))=T'(h(x))$ for every $x$, so that it makes no difference whether $x$ evolves before or after being sent by $h$. The final object is a single state that never changes; a map from it to $(X,T)$ is a state at rest, an $x$ with $T(x)=x$. The subobjects of $(X,T)$ are the subsets $Y$ of $X$ that the evolution never leaves: if $x$ is in $Y$, so is $T(x)$. Their complements need not have this property, since a state outside $Y$ may enter it later, and this is where truth acquires new values.

\medskip

To see these values, start with sets. A subset $Y$ of a set $X$ amounts to an answer, for every $x$ in $X$, to the question ``is $x$ in $Y$?'', that is, to a map $h$ from $X$ to the set $\Omega=\{\text{true},\text{false}\}$ of the two answers. The language of categories says this with a square,

\begin{Large}
\begin{equation*}
\begin{CD}
Y @>{f}>> 1\\
@V{i}VV @VV{t}V\\
X @>{h}>> \Omega
\end{CD}
\end{equation*}
\end{Large}

\noindent where $i$ is the inclusion of $Y$ in $X$, $f$ the only map from $Y$ to $1$, and $t$ the map from $1$ to $\Omega$ that picks ``true''. The square commutes, which says that $h$ sends the elements of $Y$ to ``true''; it is moreover required to be a {\it pullback}, which says that no other element is sent to ``true''. Each map $h$ arises in this way from exactly one subset. One says that $\Omega$, with $t$, is a {\it subobject classifier}. Every topos has one (it is the last condition in the endnote on toposes), but it need not have two elements.

\medskip

In the topos of evolutions the classifier must itself be an evolution, with a map $\tau$ of its own, and the map $h$ that answers ``is $x$ in $Y$?'' must respect the evolutions: $h(T(x))=\tau(h(x))$. Take four states $a$, $b$, $c$, $d$ that evolve as follows,
$$
a\longmapsto b\longmapsto c\longmapsto c,\qquad\qquad d\longmapsto d,
$$
that is, $T(a)=b$, $T(b)=c$, $T(c)=c$ and $T(d)=d$, and let $Y=\{c\}$, which the evolution never leaves. With only the answers ``true'' and ``false'', $a$ and $b$ would get ``false'' and $c$ ``true''; the step from $a$ to $b$ would then require $\tau$ to send ``false'' to ``false'', and the step from $b$ to $c$ to send ``false'' to ``true''. No $\tau$ does both. Two answers are not enough, because $a$, $b$ and $d$ lie outside $Y$ in different ways: $b$ enters $Y$ after one step, $a$ after two, and $d$ never.

\medskip

The answer must therefore record how long one has to wait. The truth value of ``$x$ is in $Y$'' is the least number $n$ such that $T^n(x)$, the state reached from $x$ after $n$ steps, is in $Y$ (with $T^0(x)=x$), and it is $\infty$, read ``never'', if there is no such $n$. The value $0$ is the true, for $x$ already in $Y$, and $\infty$ is the false; the values $1, 2, 3, \dots$ in between say ``not yet, but after so many steps''. The subobject classifier of the topos of evolutions is thus the set
$$
\Omega=\{0,1,2,3,\dots\}\cup\{\infty\}
$$
together with its own evolution $\tau$, which brings every waiting time one step closer and leaves the true and the false in place:
$$
\cdots\longmapsto 3\longmapsto 2\longmapsto 1\longmapsto 0\longmapsto 0,\qquad\qquad \infty\longmapsto\infty,
$$
that is, $\tau(n)=n-1$ for $n\geq 1$, $\tau(0)=0$ and $\tau(\infty)=\infty$. The map $t$ from the final object picks $0$, which $\tau$ leaves at rest. In our example, the truth values $h(x)$ of ``$x$ is in $Y$'' are
\begin{center}
\begin{tabular}{c|cccc}
$x$ & $a$ & $b$ & $c$ & $d$\\
\hline
$T(x)$ & $b$ & $c$ & $c$ & $d$\\
$h(x)$ & $2$ & $1$ & $0$ & $\infty$\\
$h(T(x))$ & $1$ & $0$ & $0$ & $\infty$\\
$\tau(h(x))$ & $1$ & $0$ & $0$ & $\infty$
\end{tabular}
\end{center}
and the last two rows agree: one step later, one step less to wait. As $h$ takes the value $0$ exactly on $Y$, the square is a pullback, and no other map from $(X,T)$ to $(\Omega,\tau)$ makes it one.\endnote{For any evolution \( (X,T) \) and any subobject \( Y \), let \( h(x) \) be the least \( n \) with \( T^n(x)\in Y \), or \( \infty \) if there is none. If \( h(x)=n\geq 1 \), then \( T(x) \) reaches \( Y \) after \( n-1 \) steps and not before; if \( h(x)=0 \), then \( T(x) \) is in \( Y \) too; and if \( h(x)=\infty \), then \( h(T(x))=\infty \). Hence \( h(T(x))=\tau(h(x)) \) for every \( x \), and \( h(x)=0 \) exactly when \( x\in Y \). Conversely, let \( k \) be any map from \( X \) to \( \Omega \) such that \( k(T(x))=\tau(k(x)) \) for every \( x \), and \( k(x)=0 \) exactly when \( x\in Y \). Then \( k(T^n(x))=\tau^n(k(x)) \), which is \( 0 \) exactly when \( k(x) \) is finite and \( n\geq k(x) \). So \( k(x) \) is the least \( n \) with \( T^n(x)\in Y \), or \( \infty \) if there is none: \( k=h \).}
Only $0$ and $\infty$ stay in place under $\tau$, so a map from the final object to $\Omega$, which gives the truth value of a statement about no state in particular, picks one of them: in this global sense there are only two truth values, and for a state at rest the answer is still true or false. The values $1, 2, 3, \dots$ belong to statements about states that move, and they move with them: ``$a$ is in $Y$'' has the value $2$, and ``$T(a)$ is in $Y$'' the value $1$.

\medskip

Now we can watch a law of logic fail. The law of excluded middle says that for every statement, either it or its negation is true, with no third case. It is what justifies proofs by contradiction, in which a statement is proved by showing that its negation leads to an absurdity. In the topos of evolutions, ``not $Y$'' must itself be a subobject: the largest one with no state in common with $Y$, made of the states that never enter $Y$. In our example it is $\{d\}$. So $a$ is neither in $Y$ nor in ``not $Y$'', and ``$a$ is in $Y$ or $a$ is not in $Y$'' has the value $2$, like ``$a$ is in $Y$'' itself: it is not true. Worse, ``$a$ is not in $Y$'' has the value $\infty$: it is false, and yet ``$a$ is in $Y$'' is not true, only true after two steps. Refuting the negation of a statement no longer proves the statement, and proof by contradiction is lost.

\medskip

Apart from the excluded middle, and from the axiom of choice, which would bring it back, the familiar reasoning about sets and maps goes through in the toposes we have met, sheaves and evolutions alike. In its form ``every map onto something has a map going back, which sends each point to one of the points mapped to it'', the axiom of choice does fail in the topos of evolutions: the evolution that swaps two states maps onto the one-state evolution, but no map goes back, since it would have to pick a state at rest. In a topos of sheaves, reasoning that respects these two exceptions applies word for word to sets that depend on a parameter. So the excluded middle, a law of logic that seemed beyond question, turns out to depend on the world in which we reason: it holds among sets, and fails among evolutions.

\section{Imaginary numbers}
\begin{quote} {\it ``Plus by plus of minus, makes plus of minus.\\
Minus by plus of minus, makes minus of minus.\\
Plus by minus of minus, makes minus of minus.\\
Minus by minus of minus, makes plus of minus.\\
Plus of minus by plus of minus, makes minus.\\
Plus of minus by minus of minus, makes plus.\\
Minus of minus by plus of minus, makes plus.\\
Minus of minus by minus of minus, makes minus."} \\
― Rafael Bombelli, 1572
\end{quote}

Discussing imagination in mathematics, as we do in the next section, naturally calls for an understanding  of the origins of imaginary numbers. Contrary to popular belief, imaginary numbers like \( i \) were not introduced  to solve quadratic equations such as \( x^2 + 1 = 0 \). Instead, their discovery stemmed from a deeper quest to understand the {\it real  solutions}  of cubic equations as given by Cardano's formula.  This long journey towards the recognition and acceptance of imaginary numbers is closely tied to the pioneering work of one Italian mathematician: Rafael Bombelli.

\medskip 

So,  the story starts in the early 16th century when  Scipione del Ferro, a professor of mathematics  in Bologna,   found a formula to solve cubic equations. This was a very difficult problem that had remained unsolved for at least two thousand years. 
Then, what happened is that there was a period where Scipione del Ferro had not disclosed his formula, and one of his disciples, Antonio Maria del Fiore, had challenged Nicolo Fontana Tartaglia. It wasn't a duel but a mathematical joust. So, each of the two was to give the other 30 problems, and the winner was the one who solved the most. We should appreciate the degree of civilization of that time!

\begin{figure}[H]
\begin{center}
\includegraphics[scale=0.60]{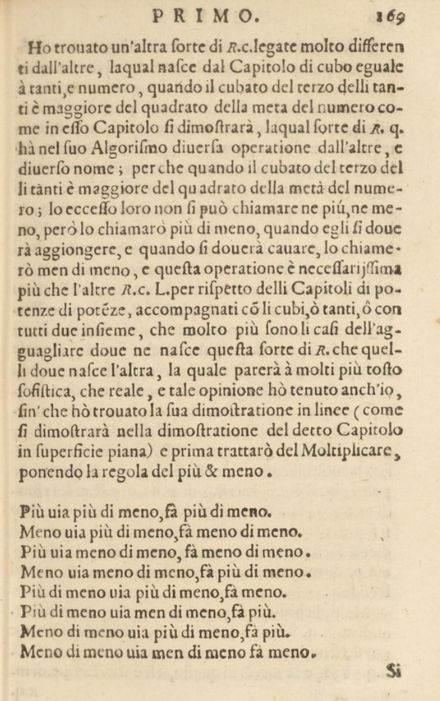} 
\end{center}
\caption{\label{fig. BombelliRules}Bombelli's rules for $i$.}\label{Bombe}
\end{figure}

It was in 1535, and Tartaglia, a week before the contest, also found a formula to solve cubic equations.
The formulas that had been obtained were formulas that worked in the case where the cubic equation has a {\it single} real solution. So the real solution is well defined. There is a formula, and it's a formula that in this case involves only real numbers and real radicals. There is  no real difficulty.
What seems extremely paradoxical is that when there are three real roots the formula does not work!  It seems something really extremely 
mysterious is happening. The Italian algebraists had met real numbers which, as was proved three centuries later, are not expressible  in terms of real radicals (of rational numbers), but can be expressed  as complex radicals.  And they expressed their confusion and frustration in dealing with such numbers by  classifying  the cubic equations that led to them  as   {\it casus irreducibilis}. A simple example of such a number  is $\cos 20^{\circ}$, which, using Cardano's formula and complex radicals,  can be written as 
\[
\cos 20^\circ =  \frac{1}{2\sqrt[3]{2}}  \left ( \sqrt[3]{1-i\sqrt{3}} + \sqrt[3]{1+i\sqrt{3}} \right )=0.93969262078590838405410927732473146993620\ldots
\]
\begin{figure}[H]
\begin{center}
\includegraphics[scale=0.60]{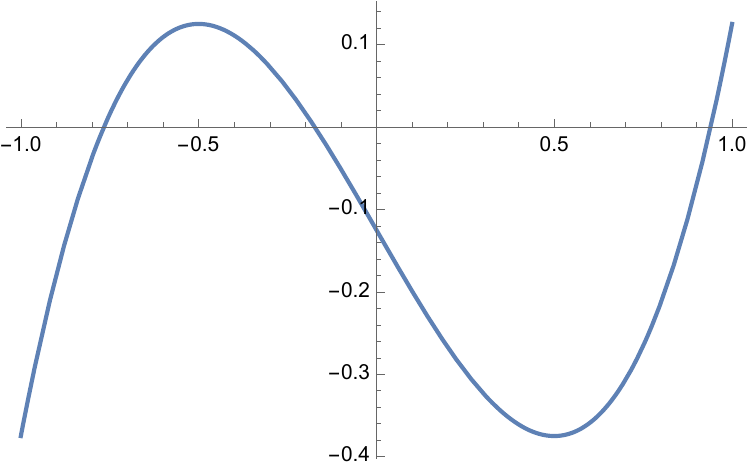} 
\end{center}
\caption{Graph of $x^3-\frac{3 x}{4}-\frac{1}{8}$; the other roots are $\cos \left(\frac{13 \pi }{9}\right)$ and $\cos \left(\frac{7 \pi }{9}\right)$.}
\end{figure}

The readers may enjoy themselves proving that this real number cannot be expressed as a single real radical $\sqrt[n]{r}$, with $r$ rational! We really need complex numbers to express real roots of some cubic equations in terms of radicals. 
And what happened, as a result, is that on this occasion, Rafael Bombelli, a reader of Cardano's \textit{Ars Magna},  invented complex numbers.

\medskip 

Today we talk about Cardano's formula, but as very often happens in mathematics, the name given to this  formula does not correspond at all to the people who discovered it. Because the people who discovered it are Scipione del Ferro and Tartaglia.
What happened is that Cardano, who was in Milan, invited Tartaglia to his place.  He wanted to pry the formula from him. Tartaglia did  not want to reveal this formula at all. But after some time, he ended up yielding by asking Cardano to swear that he would never reveal his formula. And he revealed it to him in the form of  a poem, which was actually very difficult to decipher, but which in fact contained the formula in question.  Here is the poem, in our translation.

\medskip

When the cube and the things together\\
Are equal to some discrete number,\\
Find two other numbers differing in this one.\\
Then you will keep this as a habit\\
That their product should always be equal\\
Exactly to the cube of a third of the things.\\
The remainder then as a general rule\\
Of their cube roots subtracted\\
Will be equal to your principal thing.\\
In the second of these acts,\\
When the cube remains alone\\
You will observe these other agreements:\\
You will at once divide the number into two parts\\
So that the one times the other produces clearly\\
The cube of a third of the things exactly.\\
Then of these two parts, as a habitual rule,\\
You will take the cube roots added together,\\
And this sum will be your thought.\\
The third of these calculations of ours\\
Is solved with the second if you take good care,\\
As in their nature they are almost matched.\\
These things I found, and not with sluggish steps,\\
In the year one thousand five hundred, four and thirty\footnote{In Venice the year began on March 1, so that February 1535 was still 1534.}\\
With foundations strong and sturdy\\
In the city girdled by the sea.

\medskip 

What happened after is quite ugly.  It's that Cardano learned that Scipione del Ferro also had the formula. And then, he thought he was exonerated, that he could reveal the formula. So he published the formula in his book, {\it Ars Magna}, for the whole world to know it. Now, we call it Cardano's formula, which is laughable of course. 

\medskip 
Who was Bombelli?  Rafael Bombelli, a reader of Cardano, was an engineer.  He knew very well what real numbers were. In fact, for him, only positive solutions counted. He was also a mathematician, of course. And at a certain point in his life, while he was an engineer who dealt with draining marshes, he no longer had workers at his disposal. He was received in a villa called the Villa Rufina and he stayed there for three years, and for three years, he had all the freedom to think. It was at that time that he wrote his treatise which he called {\it Algebra}.
And it was on this occasion that he really discovered complex numbers.

\medskip 

So, for mathematicians, not to bore them too much,  we put two little expressions here 
$$\sqrt[3]{\sqrt{108}+10}-\sqrt[3]{\sqrt{108}-10}, \quad \quad \sqrt[3]{2+ \sqrt{-121}}+\sqrt[3]{2- \sqrt{-121}}$$

and they have to find what these two numbers are.
Another important point is that you should never remember the formula for the solution of the cubic equation. That's not what you should remember. We don't do math by remembering a formula. Never. We remember an idea.  And it is from this idea that  you can immediately find the formula.
The idea here is to try to find a solution of the equation $x^3+p x+q=0$ in the form $x=u+v$ using that $u + v $ cubed equals   $3uv  (u + v) + u^3 + v^3$ so that fixing $uv$ appropriately one will know both the sum $u^3 + v^3$ and the product $u^3  v^3$, which allows one to get $u^3$ and $v^3$ by solving an equation of degree two.
Now, in the second expression  $\sqrt[3]{2+ \sqrt{-121}}+\sqrt[3]{2- \sqrt{-121}}$, you see there's a square root of a negative number.
Could Cardano manipulate that?  Not really.
We see clearly that if we try to naively manipulate the square roots of a negative number, it doesn't work. For example,  what do you think the product 
$$ \sqrt{-2} \, \sqrt{-3}$$
is? It is tempting to think that  it is $\sqrt{6}$. But no! It is actually  $ - \sqrt{6}$!   Bombelli  carefully explained the rules of manipulating imaginary numbers, in particular $i$ which he called {\it pi\`{u} di meno} (plus of minus) and $-i$ which he called {\it meno di meno} (minus of minus). Figure \ref{Bombe} gives a list of his rules,  a translation of which appears at the beginning of this section. 

\medskip

Bombelli dedicated many years to developing a correct and coherent understanding of complex numbers, overcoming the contradictions and confusion that surrounded their early interpretations. In his groundbreaking work {\it Algebra}, he writes:
\begin{quote}
{\it ``And although to many this will appear an extravagant thing, because even I held this opinion some time ago, since it appeared to me more sophistic than true, nevertheless I searched hard and found the demonstration, which will be noted below. ... But let the reader apply all his strength of mind, for  [otherwise] even he will find himself deceived."}
\end{quote}

\medskip 

Let us come back to the field $\C$ of  complex numbers which we used above for proving   Morley's trisector  theorem.  As we said before, there is a popular belief that  complex numbers were introduced to solve quadratic equations with negative discriminant.  Thus the need to make sense of expressions like $\sqrt{-1}$ is usually said to be the motivation behind the introduction of complex numbers.   This is indeed not true, and it may come as a surprise to our readers that it was the need to express certain {\it real} numbers by radicals that gave birth to complex numbers in  sixteenth-century Italy! As we shall explain later in the book, the first compelling reason for using complex numbers came from the discovery that the formula giving the single real root of the  cubic equation $ x^3+px+q=0$ when $\left (\frac{q}{2} \right) ^{2} +\left (\frac{p}{3} \right) ^{3}>0$ and where the cubic roots are uniquely defined as real numbers, 
$$ x= \sqrt[3]{-\frac{q}{2} + \sqrt{\left (\frac{q}{2} \right) ^{2} +\left (\frac{p}{3} \right) ^{3} }} + \sqrt[3]{-\frac{q}{2}  -  \sqrt{\left (\frac{q}{2}  \right) ^{2} +\left (\frac{p}{3} \right) ^{3} }}$$
continues to work in general provided one imagines a new number $i$ which, as we just saw,  the Italian mathematician Rafael Bombelli (1526-1572) named {\it pi\`u  di meno} (plus of minus). Bombelli's use of {\it pi\`u di meno} can be interpreted as an acknowledgment of the ambiguity and complexity involved in dealing with these new mathematical entities. His work laid  the  foundations for the later development of complex numbers and their understanding in mathematics in his book  {\it L'Algebra}, published in 1572, but written between 1557 and 1560.  Now, for sure it took   fertile imagination and  creativity on the part of Bombelli to conceive quantities which yet had no right to exist within the mathematical canon of the time. Using $i$   one rewrites the formula for the root, when $\left (\frac{q}{2} \right) ^{2} +\left (\frac{p}{3} \right) ^{3}<0,$ as  
$$ x= C-\frac{p}{3C}, \quad \quad \ C=\sqrt[3]{-\frac{q}{2} + i \sqrt{-\left (\frac{q}{2} \right) ^{2} -\left (\frac{p}{3} \right) ^{3} }}. $$
Here the cubic root defining $C$ is ambiguous since one can replace $C$ by $jC$ or $j^2C$ where $j$ is a non-trivial cubic root of $1$ that we already met for Morley's theorem. We thus get in fact a formula for the three real roots $(a,b,c)$ of the equation starting from a cubic root $C$ of the complex number $-\frac{q}{2} + i \sqrt{-\left (\frac{q}{2} \right) ^{2} -\left (\frac{p}{3} \right) ^{3} }$ and replacing $C$ by $j^2C$ for $b$ and $jC$ for $c$. In fact one can recover $C$ from the three roots $(a,b,c)$ using the formula we used for the Morley theorem, namely one gets 
$$
a + jb +j^2 c= 3C.
$$ 
The introduction, or perhaps discovery, of complex numbers had a profound and far-reaching impact on both mathematics and physics, far beyond their initial purpose of solving polynomial equations. Complex numbers not only provided elegant solutions to long-standing mathematical problems but also introduced a new way of thinking about numbers, geometry, and analysis. They unified algebra and geometry through the complex plane, leading to the development of powerful tools like complex analysis, which has applications ranging from number theory to fluid dynamics.
In physics, the role of complex numbers has been transformative. Quantum mechanics, one of the pillars of modern physics, is simply inconceivable without them. The wave functions that describe the probabilistic behavior of particles are inherently complex-valued, and the Schrödinger equation, central to quantum theory, relies on the interplay of real and imaginary components. Beyond quantum mechanics, complex numbers are essential in various fields, including electrical engineering, signal processing, and control theory, illustrating their universal significance in describing and modeling the natural world.

\medskip

In his 1938 essay ``The Causality Problem in Atomic Physics", Niels Bohr observes that quantum mechanics and relativity share deep analogies. He argues that the mathematical elegance of generalizing classical physics relies fundamentally on the inclusion of the imaginary unit, $i=\sqrt{-1}$. His text is as follows:

\begin{quote} {\it ``Even the formalisms, which in both theories within their scope offer adequate means of comprehending all conceivable experience, exhibit deepgoing analogies. In fact, the astounding simplicity of the generalization of classical physical theories, which are obtained by the use of multidimensional geometry and non-commutative algebra, respectively, rests in both
cases essentially on the introduction of the conventional symbol $\sqrt{-1}$.
The abstract character of the formalisms concerned is indeed, on closer examination, as typical of relativity theory as it is of quantum mechanics, and it is in this respect purely a matter of tradition if the former theory is considered as a completion of classical physics rather than as a first fundamental step in the thoroughgoing revision of our conceptual means of comparing observations, which the modern development of physics has forced upon us."}
\end{quote}

\section{Mathematics and imagination}
\begin{quote} {\it ``Good, he did not have enough imagination to become a mathematician."}\\
― David Hilbert\footnote{When told that a  student had decided to drop mathematics to become a poet.} 
\end{quote}

Another  major  advance due to the imaginative power of mathematicians was the introduction  of   {\it ideal numbers}  by the German mathematician  Ernst Kummer (1810-1893).  Kummer came to them through the higher reciprocity laws, which extend the law of quadratic reciprocity to higher powers; he introduced them in 1846, and from 1847 on they served Fermat's last theorem. Following Jacobi, he studied how prime numbers factor in  the ring generated by roots of unity, called the ring of {\it cyclotomic integers}.\endnote{The {\it ring of cyclotomic integers} is a special type of number ring associated with the roots of unity. It plays a fundamental role in algebraic number theory, particularly in the study of cyclotomic fields.
The \textit{\( n \)-th cyclotomic field}, denoted \( \mathbb{Q}(\zeta_n) \), is the field extension of \( \mathbb{Q} \) (the rational numbers) obtained by adjoining a primitive \( n \)-th root of unity \( \zeta_n \), where:
\[
\zeta_n = e^{2\pi i / n}.
\]
This field contains all the roots of the \( n \)-th cyclotomic polynomial:
\[
\Phi_n(x) = \prod_{\substack{1 \leq k \leq n \\ \gcd(k, n) = 1}} \left(x - e^{2\pi i k / n}\right).
\]
The \textit{ring of cyclotomic integers}, denoted \( \mathbb{Z}[\zeta_n] \), is the ring of integers in the cyclotomic field \( \mathbb{Q}(\zeta_n) \). It consists of all elements expressible as:
\[
a_0 + a_1 \zeta_n + a_2 \zeta_n^2 + \cdots + a_{n-1} \zeta_n^{n-1},
\]
where \( a_0, a_1, \ldots, a_{n-1} \) are integers. It has the following properties:
\begin{itemize}
    \item {\it Integral Basis:} The elements \( 1, \zeta_n, \zeta_n^2, \ldots, \zeta_n^{\varphi(n)-1} \) (where \( \varphi(n) \) is the Euler totient function) form an integral basis for \( \mathbb{Z}[\zeta_n] \).
    \item {\it Galois Group:} The cyclotomic field \( \mathbb{Q}(\zeta_n) \) is a Galois extension of \( \mathbb{Q} \), with Galois group isomorphic to \( (\mathbb{Z}/n\mathbb{Z})^* \), the group of units modulo \( n \).
    \item {\it Unique Factorization:} The ring \( \mathbb{Z}[\zeta_n] \) is a Dedekind domain, but it is not always a unique factorization domain. Prime decomposition in \( \mathbb{Z}[\zeta_n] \) may involve ideal factorization.
\end{itemize}
 Cyclotomic integers are central to proofs in class field theory and the study of \( L \)-functions, in 
    early attempts to prove Fermat's last theorem (e.g., by Kummer) which relied heavily on properties of \( \mathbb{Z}[\zeta_p] \) for prime \( p \), and in 
    {\it cryptography}, where  cyclotomic fields and their rings of integers appear in cryptographic constructions, including lattice-based methods.}
The same ring appears when one tries to prove Fermat's last theorem by first factoring the expression $a^n +b^n$ over the complex numbers, which for $n$ odd is
$$ a^n + b^n = \prod_{k=1}^n (a+b \zeta^k),$$ where $\zeta=\exp(2\pi i/n)$. It would help if unique factorization into primes held for these rings.  This was natural to expect, by analogy with the ring of integers $\mathbb{Z}$, and in 1847 Lam\'e presented to the Paris Academy of Sciences a proof of Fermat's last theorem that took it for granted; Liouville pointed out at the same session that it had not been proved. But Kummer had already discovered, and published in 1844, that, in general,  unique factorization fails in these  rings of cyclotomic integers!   The first instance  he discovered was for the prime $n= 23$. Much simpler instances of the failure of unique  factorization were  noted soon afterwards. For example in the ring of integers $\mathbb{Z} [\sqrt{-5}]$ of all complex numbers of the form $a+ b\sqrt{-5}$, where  $a$ and $b$  are integers,  we have the two different factorizations into primes 
$$ 6= 2\cdot 3 = (1+\sqrt{-5}) (1-\sqrt{-5}).$$
In fact, it was soon recognized that the failure of unique factorization is not an anomaly but rather the norm in rings of algebraic integers.

\medskip

Kummer thought the reason for the failure of  unique factorization is  that   we are missing some   new kind of prime numbers.  Lacking a  rigorous definition of these so-called {\it ideal prime numbers}  to restore unique  factorization,  he  found it profitable to draw analogies with another imaginative application of the idea of fictitious {\it prime elements},  popular in the field of chemistry in his time.
Let us see what mental image Kummer had of this chemical analogy a few years after he first  defined his ideal prime  numbers: 
\begin{quotation}
 \noindent {\it ``Ideal complex numbers are comparable to the hypothetical radicals
which don't exist in themselves, but only in combinations; fluor, in particular, an element which one cannot isolate, can be compared to an ideal prime factor. The notion of equivalence of ideal factors is, at bottom, the same as
that of chemical equivalence ...

Comparing the methods of chemical analysis to those of decomposition of
complex numbers one finds further surprising analogies. For, just as chemical reagents added to a dissolved substance yield precipitates, by means of
which one determines the elements contained in the substance, so, the
numbers we have denoted $\Psi(\eta)$, as reagents of complex numbers, allow one
to determine the prime factors contained in complex numbers by `putting in
evidence' a prime factor $q$, analogous to the chemical precipitate ...''}\\
--- Ernst Kummer, 1851\endnote{Quoted in Barry Mazur's review of the collected works of Ernst Kummer.}
  \end{quotation}

\medskip 

The language of mathematics was not developed enough at the time (in particular there was no set theory yet)  to easily define  concepts such as  ideals in a ring as certain subsets of the ring, as Richard Dedekind did later.  So Kummer  let his imagination  take
control of his mathematics. In the above example of the ring $R=\mathbb{Z} [\sqrt{-5}]$ one finds  that a number $a+b\sqrt{-5}\in R$ is a multiple of $1+\sqrt{-5}$ if and only if $b-a$ is divisible by $6$. One finds that  there are subsets of $R$ which resemble the set of multiples of some element of $R$ but are nevertheless not of that form. Three examples of such ``ideal numbers" are given by the following conditions on the pair of integers $(a,b)$ specifying the element $a+b\sqrt{-5}\in R$. One lets $\mathfrak{p}=\{(a,b)\mid a-b\,\ \text{even}\}$,  $u=\{(a,b)\mid a-b \,\ \text{divisible by}\ 3\}$, $v=\{(a,b)\mid a+b \, \ \text{divisible by}\ 3\}$. Using these three  ``ideal numbers" one checks that $2=\mathfrak{p}^2$ and $3=uv$ while $ (1+\sqrt{-5})=\mathfrak{p}u $ and $ (1-\sqrt{-5})=\mathfrak{p}v $. This is enough to show that the two different factorizations come from the unique one $6=\mathfrak{p}^2uv$ in terms of ideal prime numbers, if one puts parentheses in the following ways: $(\mathfrak{p}u)(\mathfrak{p}v)=\mathfrak{p}^2 (uv)$. 

\medskip 

With enough care,  Kummer was able to prove that, in general,   by adding ideal prime numbers, which fall into only a finite number of classes,  unique factorization can be achieved and this in turn helped him to prove Fermat's last theorem  in a great many cases  already around 1850, far beyond what was known before him. In fact Kummer proved that for any {\it regular prime} exponent  $n\geq 3$, Fermat's last theorem is true.\endnote{Kummer defined a prime number $p$ to be {\it regular} if it does not divide the numerators of the Bernoulli numbers $B_k$ for $k=2, 4, 6, \dots, p-3.$ The first irregular primes are  $37, 59, 67, 101, 103, 131, \dots$} 
Now the proper definition of ideal numbers and many other notions of algebraic number theory  was only  arrived at  in two competing theories, due to Dedekind and Kronecker,  in the 1870s and early 1880s.

\medskip 

\begin{figure}[H]
\begin{center}
\includegraphics[width=0.95\textwidth]{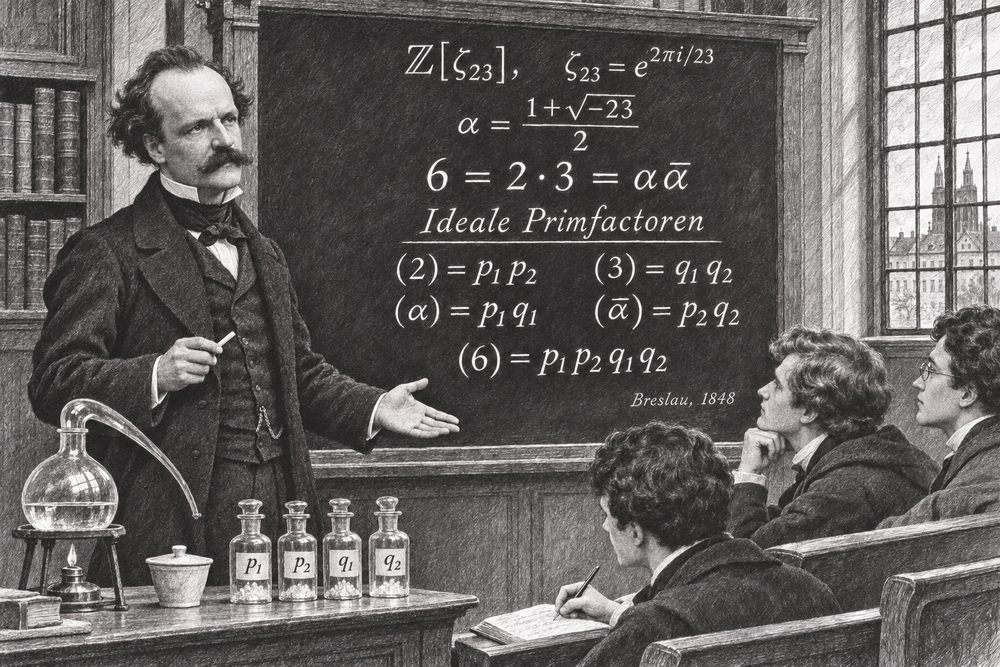}
\end{center}
\caption{An imagined lecture by Ernst Eduard Kummer in Breslau, 1848. The failure of unique factorization in certain rings of cyclotomic integers led Kummer to introduce ``ideal prime factors.'' His analogy with chemistry likened algebraic integers to compounds whose hidden constituents could be recognized through their combinations. Unique factorization was recovered at the level of these ideal constituents, preparing the way for Dedekind's later theory of ideals.}
\end{figure}

It is worth mentioning at this point the evolution of the term ideal  coined by Kummer.  After ideals of rings were introduced, the notion of ideal classes played a key role  in class field theory. Eventually  mathematicians related   them with idele classes,  a terminology introduced by Claude Chevalley. André Weil advocated in his book ``Basic Number Theory'' the fundamental role of adeles,  which establish a bridge between number theory and analysis, inasmuch as they form a locally compact ring which contains the global field as a discrete and cocompact subfield.  We shall discuss this key point in Chapter \ref{Galois} in preparation for the next step which is to consider adele classes.  Their role is to allow one to extend class field theory from the realm of groups to that of spaces. This development  uses the extension by Grothendieck of Galois theory to schemes on the one hand and noncommutative geometry on the other in order to deal with adelic spaces.

\medskip

%\begin{figure}[H]
%\begin{center}
%\includegraphics[scale=0.6]{EKummer.jpg}
%\end{center}
%\caption{Ernst Kummer}
%\end{figure}

It is  important to  emphasize  that the story of Kummer's invention or discovery of ideal prime numbers and the influence of an analogy with chemical analysis  in his thinking is not an isolated incident. In fact   such analogies between fields that seem so far apart, 
from time to time, play a significant role  in the practice of mathematics, especially in  its most creative phase when ideas are created and experimented with for the first time.  In 1878, the English  mathematician James Sylvester (1814-1897) wrote a short letter to Nature magazine to communicate his fascinating discovery of a new analogy between Kekul\'e's valence theory  for  molecular structures of chemical compounds and the invariant theory of binary forms in algebra: 

\begin{quote}
{\it ``IT may not be wholly without interest to some of the readers of NATURE to be made acquainted with an analogy that has recently forcibly impressed me between branches of human knowledge apparently so dissimilar as modern chemistry and modern algebra. I have found it of great utility in explaining to non-mathematicians the nature of the investigations which algebraists are at present busily at work upon to make out the so-called Grundformen or irreducible forms appurtenant to binary quantics taken singly or in systems, and I have also found that it may be used as an instrument of investigation in purely algebraical inquiries. So much is this the case that I hardly ever take up Dr. Frankland's exceedingly valuable “Notes for Chemical Students,” which are drawn up exclusively on the basis of Kekul\'e's exquisite conception of valence, without deriving suggestions for new researches in the theory of algebraical
 forms."}\\
--- James Sylvester\endnote{The letter of  Sylvester  was 
published in Nature on 7 February 1878.}
\end{quote}

In fact such analogies abound in mathematics, to such an extent that we can even say  most original works have roots in analogies. 

\begin{figure}[H]
\begin{center}
\includegraphics[scale=1.2]{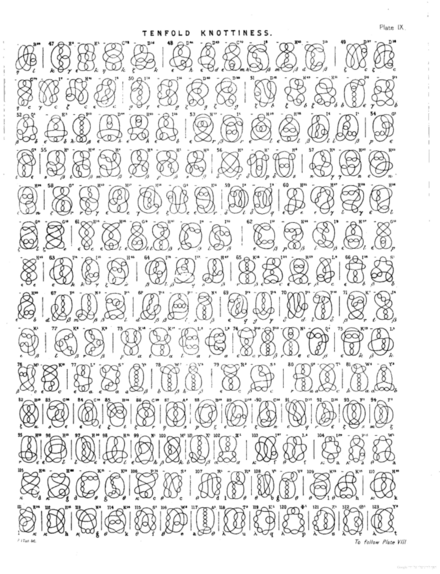}
\end{center}
\caption{Tenfold Knottiness, plate IX, from Peter Guthrie Tait's article ``On Knots", 1885.}
\end{figure}

\medskip 

 In the 1870s the British  mathematician and physicist  Peter Guthrie Tait played a foundational role in the emergence of knot theory, particularly through his pioneering studies of  knots as models of atoms. Tait’s work was inspired by the scientific zeitgeist of his time, including ideas from Lord Kelvin's vortex theory of atoms, which proposed that atoms were knotted vortices in the ether. Although the vortex atom theory was eventually discarded, it created  significant interest in the mathematical study of knots. Tait’s knot tables, published in the late 19th century, marked the first systematic attempt to classify knots.

\medskip

Great refinement   and  enrichment of the  mathematical language is always a result of a need to express things  for which  there are no  known ways to say them! As if  the existing language is only adequate   to say  things that are not worth saying any more!  The poet  T. S. Eliot, reflecting on his own experience, certainly nonmathematical,  captured this situation elegantly: 

\begin{quote}
\noindent {\it  
``Trying to learn to use words, and every attempt\\
Is a wholly new start, and a different kind of failure\\
Because one has only learnt to get the better of words\\
For the thing one no longer has to say, or the way in which\\
One is no longer disposed to say it. And so each venture\\
Is a new beginning, a raid on the inarticulate\\
With shabby equipment always deteriorating\\
In the general mess of imprecision of feeling,\\
Undisciplined squads of emotion. And what there is to conquer ...''}\\
--- T. S. Eliot, Four Quartets
\end{quote}

It is unfortunate that the practice of mathematics as a  highly imaginative and romantic endeavor is often lost in public perception of mathematics and mathematicians. 
Mathematicians have a fertile imagination and the language of mathematics is highly imaginative. Mathematics is  created  by analogy, metaphor,  visual and sensory comparisons, in short by intuition.  Henri Poincar\'e once wrote:
\begin{quotation}
\noindent {\it ``It is by logic that we prove, but by intuition that we discover. To know how to criticize is good, to know how to create is better.''}\\
--- Henri Poincar\' e, Science and Method
\end{quotation}

   Yet there is a common belief, unfortunately held by many including highly educated people, that since mathematics is an exact science (what does it mean even to say this?), it is necessarily dry and rigid  with well-defined boundaries and  every term   used by mathematicians has a well-defined and precise meaning. One wonders if mathematicians, or perhaps mathematics instructors,  are not  partly  responsible for such misconceptions!

\medskip

In  fact, in reality    if mathematicians always followed  a pristine and purely formal language and logic,  mathematics would have never progressed as much as it did. Some of the most interesting and fertile parts  of mathematics are areas in which, initially, we did not know exactly what we were talking about, or even  the concepts used  turn out not to  be expressible  within the formal structure of the  mathematics of the time. The history of mathematics is rife with  liberal and free use of ill-defined concepts, which, only in some cases, came to be absorbed in the formal structure of the language of mathematics. In addition to Kummer's  ideal primes, we can mention Dirac's delta functions, used even today by physicists, which certainly cannot exist as originally conceived by Dirac, Heaviside,  and others,   but found their  correct formulation  much later in the theory of distributions of Laurent Schwartz. Feynman path integrals are  another example which we still don't know how to rigorously define, yet  are extremely useful in physics and even in mathematics.

\medskip

As a final example, we shall discuss another  still mysterious mathematical entity called {\it ``The field with one element"}  denoted by the symbol $\F_1$.  Let us first say that in its usual definition, a field must at least have two elements, so that a field with one element is not a standard concept of  modern algebra. The origin of this concept can be traced back to a paper of Jacques  Tits entitled ``Sur les analogues algébriques des groupes semi-simples complexes":

\begin{figure}[H]
\begin{center}
\includegraphics[scale=0.6]{TitsQuote1.pdf}\\
\end{center}
\caption{An excerpt from a 1957 paper of Jacques  Tits where   the idea of a field with one element is introduced for the first time. (Tits's note 19: « $K_1$ n'est généralement pas considéré comme un corps ».)}
\end{figure}

\begin{quote}

{\it ``We saw in \S 9 that the Chevalley groups over a given field $K$ and the
geometries over $K$ corresponding to all Witt--Dynkin diagrams are determined,
through the general propositions of \S\S 5 to 8, once the geometries
corresponding to the diagrams of Fig.~4 are known. One may then consider
associating to these latter diagrams other geometries than those indicated
in \S 9, and investigate whether the general propositions of \S\S 5 to 8
still lead to associating with the other Witt--Dynkin diagrams (or at least
with some of them) uniquely determined geometries. This is what we shall do
here.

\medskip 

We denote by $K = K_1$ the `field of characteristic~1,' formed from the
single element $1 = 0$. It is natural to call an $n$-dimensional projective
space over $K$ a set $\mathscr{P}_n$ of $n+1$ points, in which all subsets are considered
as linear varieties, the dimension of a variety being the number of points that
constitute it, minus one; and to call a projectivity of $\mathscr{P}_n$ an arbitrary
permutation of these points. One then defines, following (3.1), the
$n$-dimensional projective geometry over $K$, denoted $\Pi_{n,K}$."}\\
--- Jacques Tits\footnote{Jacques Tits, {\it Sur les analogues algébriques des groupes semi-simples complexes.}
Colloque d’algèbre supérieure, pp. 261-289, 1957.}
\end{quote}

Regarding the search 
 for a satisfactory incarnation of $\F_1$, let us quote  
 Yuri Manin,  who advocated this in several papers:  

\begin{figure}[H]
\begin{center}
\includegraphics[scale=0.3]{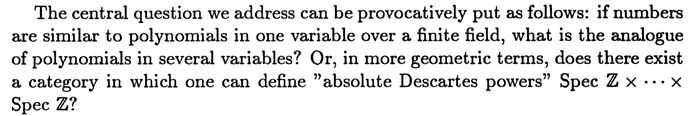}\\
\end{center}
\caption{Y. Manin on the field with one element (Lectures on zeta functions and motives, Astérisque 228 (1995), 121--163).}
\end{figure}
One can use the terminology of Andr\' e Weil and talk about a ``Metaphysics of $\F_1$".  In his text  Weil explains the power of vague and sometimes confusing  analogies in bringing ideas from one area of mathematics to another:

\begin{quote}
{\it ``Mathematicians of the eighteenth century used to talk about the `metaphysics of infinitesimal calculus,' the `metaphysics of the theory of equations.' By this, they meant a set of vague analogies, hard to grasp and hard to formulate, which nevertheless seemed to them to play an important role at a given moment in mathematical research and discovery. Did they slander the `true' metaphysics by borrowing its name to denote what, in their science, was the least clear? I will not attempt to clarify this point. In any case, the word must be understood here in their sense; the `true' metaphysics, I will take care not to touch.

Nothing is more fruitful, all mathematicians know, than these obscure analogies, these murky reflections from one theory to another, these fleeting caresses, these inexplicable confusions; nothing also gives more pleasure to the researcher. A day comes when the illusion dissipates, the presentiment turns into certainty; the twin theories reveal their common source before disappearing; as the Gita teaches, we attain knowledge and indifference at the same time. Metaphysics has become mathematics, ready to form the substance of a treatise whose cold beauty can no longer move us."\footnote{Andr\'e Weil, De la m\'etaphysique aux math\'ematiques.}}
\end{quote}
It might seem that the time when  the search for new concepts deserved the name of ``Metaphysics"  is  long gone, but Andr\' e Weil's description applies perfectly to the search for $\F_1$.\footnote{Alain Connes and Caterina Consani, {\it On the metaphysics of $\F_1$}, Atti Accad. Naz. Lincei Cl. Sci. Fis. Mat. Natur. 35 (2024),
 no. 1, pp. 121–154.}\endnote{The idea of a ``field with one element,'' usually denoted $\mathbb{F}_1$, has emerged as one of the most tantalizing metaphors in modern algebraic geometry and number theory. At first glance the notion seems paradoxical, since the axioms of a field require at least two distinct elements, $0$ and $1$. Yet, beginning with Jacques Tits in the 1950s, mathematicians have pursued the idea that many of the deepest phenomena in algebra and geometry, particularly those linking finite fields, algebraic groups, and arithmetic geometry, can be better understood by admitting a hypothetical ground object $\mathbb{F}_1$. Tits observed that the Chevalley groups over finite fields $\mathbb{F}_q$ exhibit a striking regularity in their orders: these orders are polynomials in $q$ which, once divided by a suitable power of $q-1$, yield at $q=1$ the orders of the corresponding Weyl groups. For instance, the number of elements of $GL_n(\mathbb{F}_q)$ is a polynomial in $q$ divisible by $(q-1)^n$, and when the quotient is evaluated at $q=1$ one obtains the order $n!$ of the symmetric group $S_n$. This simple but profound observation suggested that the Chevalley groups arise as algebraic groups ``over $\mathbb{F}_1$,'' with their Weyl groups appearing as $\mathbb{F}_1$-points. Thus began the heuristic idea that algebraic groups and more general varieties could be defined over this elusive field.

The challenge of giving $\mathbb{F}_1$ a rigorous mathematical meaning has occupied many researchers. Yuri Manin emphasized that geometry over $\mathbb{F}_1$ should serve as a unifying framework for number theory and algebraic geometry, with the hope of shedding light on the Weil conjectures and ultimately the Riemann hypothesis. In particular, Manin suggested that the zeta function of $\operatorname{Spec}\mathbb{Z}$ might be seen as the zeta function of a curve over $\mathbb{F}_1$, by analogy with the function field case where the zeta function of a curve over $\mathbb{F}_q$ governs the distribution of rational points. This analogy motivates the search for a geometry over $\mathbb{F}_1$ that behaves like the limit of geometry over finite fields as $q \to 1$.

Kapranov and Smirnov developed these ideas by replacing vector spaces over a field $K$ by pointed sets for $K\to \mathbb{F}_1$ and wrote on cohomology determinants and reciprocity laws. A. Deitmar based a geometry over $\mathbb{F}_1$ on commutative monoids, which he took as the rings over $\mathbb{F}_1$, while C. Soul\'e proposed a framework for varieties over $\mathbb{F}_1$ behind which, as Connes and Consani later found, lies a category gluing monoids with commutative rings.

Another major development arose in the work of Alain Connes and Caterina Consani, who connected $\mathbb{F}_1$-geometry to noncommutative geometry. Their approach emphasizes the arithmetic site: a topos equipped with a natural structure sheaf capturing the action of the multiplicative semigroup of positive integers. This framework allows one to interpret zeta functions as counting functions over generalized $\mathbb{F}_1$-schemes and provides a spectral interpretation of the zeros of zeta functions in the spirit of Hilbert and Pólya. Connes, in particular, has argued that the adele class space of $\mathbb{Q}$ should be thought of as a geometric object defined over $\mathbb{F}_1$, where the scaling action plays the role of Frobenius.

Technically, many of these approaches converge on the idea that algebraic geometry over $\mathbb{F}_1$ should be described in terms of monoids rather than rings. For example, Deitmar proposed defining an $\mathbb{F}_1$-scheme as a scheme built from commutative monoids, directly mimicking the construction of schemes from commutative rings. In this picture, the spectrum of a monoid serves as the basic affine building block, and base extension to $\mathbb{Z}$ is achieved by passing from a monoid $M$ to its monoid ring $\mathbb{Z}[M]$. This recovers familiar algebraic varieties, while preserving a combinatorial shadow over $\mathbb{F}_1$. This approach also aligns with the philosophy that toric varieties, which are built from monoids and have combinatorial fans as their skeletons, provide the prototypical examples of varieties over $\mathbb{F}_1$.

Applications and motivations for developing $\mathbb{F}_1$-geometry are diverse. In representation theory, it provides a conceptual explanation for the appearance of Weyl groups at the ``$q=1$'' limit of Chevalley groups. In arithmetic geometry, it offers a framework for treating $\operatorname{Spec}\mathbb{Z}$ as a curve over a base field, opening a path toward analogies with the Weil conjectures. In noncommutative geometry, it suggests that zeta functions arise as counting functions over generalized spaces beyond classical schemes, tied to spectral triples and operator algebras. In tropical geometry, it motivates the interpretation of tropical varieties as degenerations of varieties over $\mathbb{F}_1$.  

The field with one element thus remains a guiding metaphor, not yet fully unified in a single definition but rich with overlapping approaches. Its pursuit illustrates the deep belief that arithmetic and geometry, combinatorics and analysis, commutative and noncommutative structures, are shadows of a larger synthesis. In this sense, $\mathbb{F}_1$ is less a field than a vision: a limit object where algebra and geometry meet in their most primordial form, offering a possible key to the deepest mysteries of number theory.}

\medskip

A completely different line of thought  led mathematicians to extend the notion of ring to that of ``Ring Spectra"\endnote{The concept of a spectrum in homotopy theory is vastly different from the notion of a spectrum in algebra, analysis, or physics. In homotopy theory, a {\it spectrum} is a sequence of pointed topological spaces \( \{E_n\}_{n \geq 0} \) together with structure maps \( \Sigma E_n \to E_{n+1} \), where \( \Sigma \) denotes the suspension functor. Spectra generalize the notion of spaces in a stable setting, providing a framework for studying phenomena that stabilize under suspension.
The \( n \)-th homotopy group of a spectrum \( E \) is defined as:
\[
\pi_n(E) = \lim_{k \to \infty} \pi_{n+k}(E_k),
\]
where \( \pi_{n+k}(E_k) \) is the usual homotopy group of the space \( E_k \).
The {\it sphere spectrum}, denoted by \( \mathbb{S} \), is one of the most fundamental  examples of a spectrum. It serves as the spectrum that represents the 
{\it stable homotopy groups of spheres} and acts as the ``unit'' in the category of spectra under the smash product, analogous to the role of \( \mathbb{Z} \) in the category of abelian groups.
The sphere spectrum is constructed as follows: 
\begin{itemize}
    \item {\it Spaces:} The \( n \)-th space in the spectrum is the \( n \)-sphere \( S^n \), viewed as a pointed space with a basepoint.
    \item {\it Structure maps:} The structure maps are the canonical homeomorphisms:
    \[
    \Sigma S^n \to S^{n+1},
    \]
 where \( \Sigma S^n \) is the suspension of \( S^n \).
\end{itemize}
The homotopy groups of the sphere spectrum \( \pi_k(\mathbb{S}) \) are the {\it stable homotopy groups of spheres}:
\[
\pi_k(\mathbb{S}) = \lim_{n \to \infty} \pi_{n+k}(S^n).
\]
These groups encode stable phenomena in homotopy theory and are central to algebraic topology.
Maps from the sphere spectrum to another spectrum \( X \) correspond to the stable homotopy groups of \( X \):
    \[
    \pi_k(X) = [\mathbb{S}, X]_k,
    \]
    where \([\mathbb{S}, X]_k\) denotes the set of maps of degree \( k \) in the stable homotopy category.
The sphere spectrum provides the base for defining and understanding other spectra, such as \( H\mathbb{Z} \) (ordinary cohomology) or \( K \)-theory spectra.       

A {\it ring spectrum} is a structured object in homotopy theory that generalizes the notion of a ring to the stable homotopy category. It encodes both additive and multiplicative structures in a homotopical framework.
A ring spectrum \( E \) consists of:
\begin{itemize}
    \item {\it Additive Structure:} A spectrum with a homotopy commutative and associative addition operation.
    \item {\it Multiplicative Structure:} A pairing \( \mu: E \wedge E \to E \), where \( \wedge \) denotes the smash product of spectra, that satisfies associativity and unitality up to coherent homotopy.
    \item {\it Unit Map:} A map \( \eta: \mathbb{S} \to E \), where \( \mathbb{S} \) is the sphere spectrum, acting as the multiplicative identity.
\end{itemize}
A ring spectrum \( E \) defines a generalized cohomology theory, where the cohomology groups of a topological space \( X \) are given by:
\[
E^n(X) = [X, \Sigma^n E],
\]
where \( [X, \Sigma^n E] \) denotes the set of homotopy classes of maps from \( X \) to the \( n \)-fold suspension of \( E \). The multiplicative structure of \( E \) induces a graded ring structure on the cohomology groups \( E^*(X) \). Examples of ring spectra include:
\begin{itemize}
    \item {\it Complex cobordism spectrum (\( MU \)):} Represents complex cobordism theory and is an \( E_\infty \)-ring spectrum.
    \item {\it K-Theory spectrum (\( K \)):} Represents topological \( K \)-theory with a natural ring structure via the tensor product of vector bundles.
    \item {\it Eilenberg--Mac Lane spectrum (\( H\mathbb{Z} \)):} Represents singular cohomology with integer coefficients and has a simple ring structure.
\end{itemize}
} which turn out to be the right context to develop cyclic homology introduced by  Alain Connes  in 1981. These ring spectra allow one to represent cohomology theories $H^*(X)$ in terms of homotopy classes of maps from $X$ to the levels of the spectrum. We need not enter into  the technicalities here, but the novelty that came out from this generalization is that the sphere spectrum then appears as an absolute generalized ring (they were called ``brave new rings") over which the ring of integers appears as an algebra. Moreover it turns out that  Graeme Segal gave a model for connective spectra in which, thanks to the work of Lydakis, the smash product is associative, thus avoiding the complications due to ``associativity up to homotopy". 

\medskip

\medskip

Let us now discuss a bit of history of the development of $\mathbb{S}$-algebras and generalizations of abelian groups.
Around 1987, a conference was organized in  Oberwolfach devoted to cyclic homology and related aspects of homotopy theory. It was at this conference that Connes  first encountered the ideas which would eventually motivate the subsequent developments described here. In particular, Tom Goodwillie presented the perspective that the ring of integers can be regarded as an algebra over the sphere spectrum. This observation was striking, although at the time it was not immediately clear how to follow it up in a systematic way. Over time, however, it became apparent that this line of thought pointed to a framework of considerable importance.

\medskip 

The general difficulty lies in the nature of homotopy theory itself. Working directly in this setting makes it challenging to do analysis, since the spaces involved behave more like “clouds” which cannot be directly controlled. For this reason, in later joint work of Connes with C.~Consani, the focus was shifted to situations which are more controllable, while still preserving the correct generalizations. Central to this approach is the task of extending the notion of an abelian group. Once one has a robust generalization of abelian groups, one can pass to algebras by means of monoidal categories. The main challenge, therefore, is to identify the appropriate extension of the concept of abelian group.

\medskip 

The guiding idea arises from a simple observation: an abelian group carries with it a notion of {\it divisors}  with values in that group. A divisor on a set is a finite subset, where to each point of the subset one attaches an element of the abelian group. This notion naturally defines a covariant functor. Indeed, given a map of pointed sets, one pushes forward divisors by summing over the fibers. In this sense, what truly matters about an abelian group is not merely the underlying set with its addition, but the functor which assigns to every pointed set the set of divisors valued in the group.

\medskip 

From this perspective, previous attempts to generalize abelian groups and algebras are encompassed by the framework of {\it $\Gamma$-rings}, a notion originating with Graeme  Segal. In the additive case, these appear as {\it $\Gamma$-sets.} It is natural to describe them as $\mathbb{S}$-modules, where 
$\mathbb{S}$ is the identity functor sending each finite pointed set to itself. Under the correspondence with homotopy theory, this identity functor matches with the sphere spectrum, while the construction via divisors corresponds to the Eilenberg–Mac Lane construction, which defines cohomology theories. More precisely, the framework of $\Gamma$-sets is a combinatorial version of spectra: there is a functor from $\Gamma$-sets to spectra under which the identity functor corresponds to the sphere spectrum, for which the symbol $\mathbb{S}$ is usually reserved in homotopy theory. This is why we keep the notation $\mathbb{S}$-algebra, although in many ways $\mathbb{F}_1$-algebra would be the correct one. The coherence of this framework is striking.

\medskip 

One of the first convincing successes of this approach concerned the problem of defining varieties over the field with one element, $\mathbb{F}_1$. C.~Soulé had earlier proposed constructions in this direction. In the work of Connes and  Consani, a category was identified which lay behind Soulé’s construction: it was obtained by gluing the category of monoids, developed in particular by Deitmar, with the category of commutative rings, using representable functors. This larger category contained both monoids and commutative rings as special cases. A turning point came with the realization that this glued category is, in fact, a full subcategory of the category of $\Gamma$-rings or, equivalently, $\mathbb{S}$-algebras. The latter framework encompasses monoids, commutative rings, and more exotic structures, including those associated to {\it hyperstructures.} In our view, $\mathbb{S}$-algebras provide the most promising candidate for unifying the various attempts at generalization.

\medskip 

Another striking development relates to ideas proposed by Yuri Manin, who suggested that $\mathbb{Z}$ should be viewed as a ring of polynomials. Consani and Connes found that the ring of integers is a ring of polynomials over $\mathbb{S}$, albeit with the surprising generator $-2$, a fact which played a key role in their proof of a Riemann–Roch theorem for the integers. In their work on the “metaphysics of $\mathbb{F}_1$” they then gave a precise definition of what it means to be a ring of polynomials, not only over the sphere spectrum (corresponding to the identity functor), but also over its finite extensions. This provided a realization of Manin’s dream of interpreting $\mathbb{Z}$ as a polynomial ring over $\mathbb{F}_1$.

\medskip 

In  joint work,  Consani and  Connes developed a  version of Segal's theory which gives a concrete incarnation ${\mathbb S}$ of the absolute base associated to the sphere spectrum. One can describe very simply the generalization of abelian groups which suffices to develop the new theory. One observes that given an abelian group $A$ it is in fact encoded by the functor $HA$ from finite pointed sets to pointed sets which associates to a finite pointed set $F$ the pointed set $HA(F)$ of $A$-valued divisors on $F$, \ie of maps $\phi:F \to A$ which are $0$ on the base point. The abelian group law of $A$ allows one to turn $HA$ into a covariant functor since for $f:F\to G$ the image $HA(f)(\phi)$ evaluated at a non-base point $y\in G$ will just be 
$$
(HA(f)(\phi))(y):=\sum_{x, \ f(x)=y} \phi(x).
$$
 It turns out that no information is lost in  passing from the abelian group  $A$ to the functor $HA$ and that, moreover, the category of pointed functors  from finite pointed sets to pointed sets, endowed with natural transformations as morphisms, becomes, using the idea of Lydakis, a monoidal tensor category. The absolute base then is simply the identity functor. It is thus tempting to switch the notation from  ${\mathbb S}$ to $\F_1$ for this absolute base. 
The ring $\Z$ of integers appears as the ring of polynomials with coefficients in ${\mathbb S}=\F_1$ while the generator is the number $-2$. The naive reason behind this is that any $n\in \Z$ can be uniquely written as a finite sum of powers of $-2$ with coefficients in $\{0,1\}$. The non-trivial relation among such polynomials   allowing one to perform all computations is 
$$
1+1=X+X^2.
$$

\medskip 

Finally, another important strand concerns cyclic homology. Topologists have shown that the natural base for cyclic homology is the sphere spectrum. This observation strongly supports the perspective that $\mathbb{F}_1$ should be understood in terms of the $\mathbb{S}$-algebras described above. It also raises the open question of developing cyclic homology not only at the topological level, where it has already led to many applications, but directly at the level of $\mathbb{S}$-algebras. This remains an important direction for further research.

 \newpage
\theendnotes
\setcounter{endnote}{0}

\chapter{Of algebras and geometries}

\label{Duality}

In this chapter, we found it fitting to  start  with two  quotes from renowned mathematicians, Jean le Rond d'Alembert  (1717-1783), 
\begin{quotation}
\noindent {\it ``Algebra is generous; she often gives more than is asked of her,''}
\end{quotation}
and Hermann Weyl (1885-1955), 
\begin{quotation}\noindent{\it ``In these days the angel of topology and the devil of abstract algebra fight for the soul of each individual mathematical domain.''}
\end{quotation}
It is  interesting  to note that  while they  lived   nearly two centuries apart, both are concerned about the nature of algebra.  While  d'Alembert displays a clear  affinity for algebra,  Weyl goes  as  far as  even ``demonizing"   the subject!  Yet, these disparate perspectives shed light on the complex and intricate relationship that exists between the fields of geometry and algebra. They hint at an intriguing interplay of adoration and disdain that characterizes the very nature of  the relation between these two subjects. 

\medskip 
Let us now venture  deeper into the notion of  the generosity of algebra   advanced by  d'Alembert. As is widely known, Descartes, and independently Fermat (whose contribution is often overlooked in this regard), revolutionized the integration of algebra and geometry by introducing 
 {\it coordinates} in the plane. As a result of this  idea, suddenly, a seemingly ordinary equation in algebra such as
$$x^2 +y^2 =1$$
could be given a geometric interpretation which  intricately connects  it to the  shape  of a circle. In fact, one could go so far as to assert that this equation became synonymous with the notion of a circle itself. 
To comprehend this remarkable transformation, we need only introduce orthogonal coordinates denoted by $x$ and $y$ in the plane, and assign each point in the plane a unique label---a pair of real numbers $(x, y)$---representing the signed distances from the point to the $y$-axis and to the $x$-axis.

\medskip 

Thus an equation like  $x^2+y^2=1$ is not just a simple  algebraic  expression, but rather a representation of a set of points forming a shape,  in fact a curve, in the plane. However, this  correspondence  extends beyond this particular equation and applies to any equation of the form $p(x, y)=0$, where $p$ is a polynomial or even a function of two variables.  This breakthrough insight was made by Ren\'e Descartes and Fermat. In the case  of Descartes this  innovative approach to combining algebra and geometry allowed him to solve some  difficult geometric 
problems by algebraic means.  In  the opening paragraph of his   {\it La G\'{e}om\'{e}trie},  Descartes  boldly  puts forward  his philosophy that all geometric problems can be solved using algebra: 

\begin{quote}
{\it ``All geometrical problems may be easily reduced to such terms that
afterwards one only needs to know the lengths of certain straight lines in
order to construct them."} (Descartes)
\end{quote}

\begin{figure}[H]
\begin{center}
\includegraphics[scale=0.3]{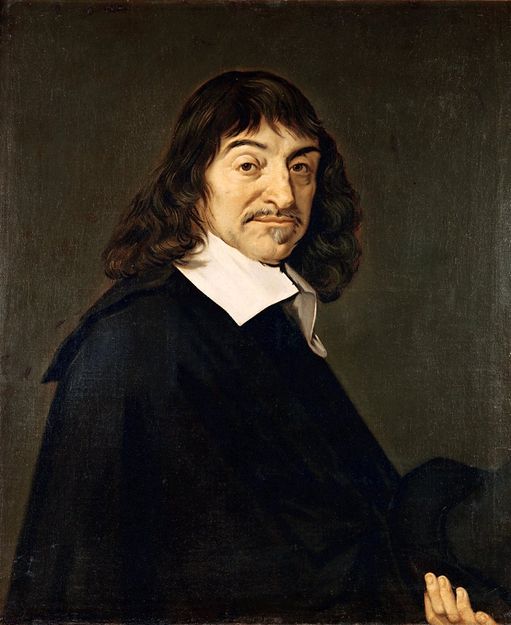}
\end{center}
\caption{Ren\'e Descartes (1596-1650)}
\end{figure}

A well-known  example, in fact  the problem that motivated the introduction of  coordinates by Descartes, was  the problem of Pappus: having given a number of straight lines, to find the geometric locus of a point such that  the product of the lengths of the perpendiculars (or lines with given inclinations) to half of them  has a constant ratio to the product of the distances to the other half.\endnote{See: Bos, Henk, {\it Redefining Geometrical Exactness: Descartes’ Transformation of the Early Modern Concept of
Construction, }Springer-Verlag, 2001.} For example, using coordinates,  Descartes  showed  that the Pappus curve for  the four-line problem is a  possibly degenerate   conic section (see the Figure below).

\begin{quote}
{\it ``Having now made a general classification of curves, it is easy for me to demonstrate the solution which I have already given of the problem of Pappus. For, first, I have shown  that when there are only three or four lines the equation which serves to determine the required points is of the second degree. It follows that the curve containing these points  must belong to the first class, since such an equation expresses the relation between all points of curves of Class I and all points of a fixed straight line. When there are not more than eight given lines the equation is at most a biquadratic, and therefore the resulting [Pappus] curve belongs to Class II or Class I. When there are not more than twelve given lines, the equation is of the sixth degree or lower, and therefore the required curve belongs to Class III or a lower class, and so on for other cases."}\footnote{Descartes, La G\'{e}om\'{e}trie, Book Two.}
\end{quote}

\medskip

\begin{figure}[H]
\begin{center}
\includegraphics[scale=0.8]{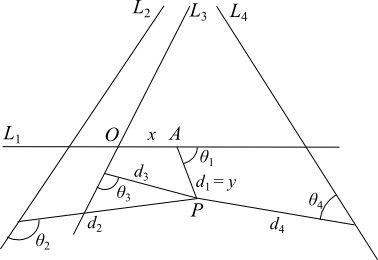}
\end{center}
\caption{Four-line Pappus problem as  treated by Descartes: he introduced a coordinate system along one of the lines, $L_1$, and the segment $d_1$ and described the locus of a point $P$ such that the ratio $d_1d_2 : d_3d_4$ is constant,  by its coordinates in that system (see H. Bos, 2001).}
\end{figure}

Descartes' pioneering work,  {\it La G\'{e}om\'{e}trie},   exploring  the relationship between equations and shapes, was published in 1637 as an appendix to his major work, {\it Discours de la m\'{e}thode}.  The  publication of {\it La G\'{e}om\'{e}trie}  marked a significant milestone in the development of mathematics, as  the founding text of algebraic geometry.  It  laid the foundations for a deeper understanding of the connections between algebraic equations and geometric shapes, enabling mathematicians to see algebra as geometry and geometry as algebra.

  \begin{figure}[H]
\begin{center}
\includegraphics[scale=0.29]{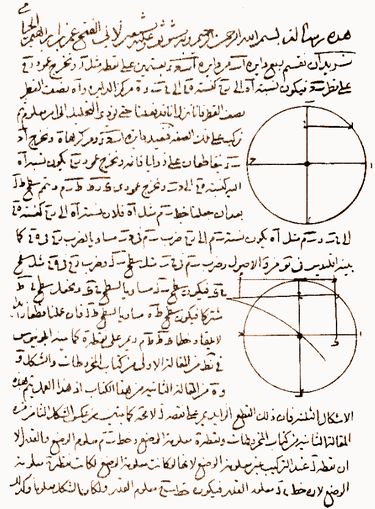}
\end{center}
\caption{Omar Khayyam's geometric algebra: solving a 3rd-degree equation by intersecting a circle and another  conic section  circa $1100$ AD is an example of algebra-geometry correspondence and a   precursor to Descartes' analytic geometry.}
\end{figure}

After this brief introduction to the algebraic (or analytic,   as it used to be called) geometry of Descartes, let us explain the generosity of algebra in the case of the equation  $x^2 + y^2 = 1. $  
 At first glance this equation may appear to represent just  a circle in the plane.  But there is more to it. In fact  by considering different domains for the variables, such as complex numbers, finite fields, or other fields, even commutative rings, we uncover distinct `circles' in their respective universes. Perceiving these `circles'  requires  a trained  intuition, as they may exhibit diverse characteristics depending on the underlying ring. 

\medskip 

For example over the complex numbers we see that we don't have a topological circle 
at all, rather a sphere with two points missing. Where are those two points and how can we detect them? The easiest is to  compactify the complex affine plane $\C^2$  by embedding it into the complex projective plane. Then we see that our equation takes the homogeneous  form $x^2+y^2 =z^2$. Points where $z\neq 0$ correspond to  the original equation $x^2+y^2 =1.$ But when $z=0$ we obtain two new points $(x,y,z)=(1, i,0)$ and $(x,y,z)=(1,- i,0)$  that are hidden from the uninitiated eye. These so-called {\it cyclic points} have the property that any circle in the real plane, once  complexified and compactified as above, passes through these two points.  

\medskip 
When written in the homogeneous  form $x^2+y^2 =z^2$, the equation of the circle is the same as the relation between the sides of a right triangle, \ie of Pythagorean triples (which we met in Chapter \ref{Language}  with the question ``find $x$"), and solving this equation in rational numbers is one of the earliest achievements of Babylonian mathematics.  The clay tablet  ``Plimpton 322"  was written around 1800 BC 
 in southern Iraq. (See Section \ref{GeoAlg} for a picture.)  New York publisher George Arthur Plimpton purchased it from an archeological dealer in  1922, and gave it with the rest of his collection to Columbia University in the mid-1930s.  Famously, the mathematician and historian of science   Otto Neugebauer (1899-1990) and Abraham Sachs (1915-1983)\endnote{Neugebauer, O.; Sachs, A. J. (1945), Mathematical Cuneiform Texts, American Oriental Series, vol. 29, New Haven: American Oriental Society and the American Schools of Oriental Research, pp. 38-41.}
 discovered that the tablet contains a list of 15 Pythagorean triples, some of them quite large, rather than records of commercial transactions as previously thought!

\medskip

From a modern perspective,  the conceptual meaning of the Babylonian list of Pythagorean triples is that the homogeneous equation $x^2+y^2 =z^2$ defines a rational curve, with rational parametrization of the form
$$
(s,t)\mapsto (s^2-t^2,2 st, s^2+t^2)=(x,y,z). 
$$
When we look at the curve $x^2+ y^2=1$, there are some  major differences between the real and complex cases. For example, we know that over the real numbers 
the circle  forms a group with multiplication law 
$$ (x_1, y_1) (x_2, y_2) = (x_1 x_2-y_1y_2,  \, x_1y_2 + x_2y_1).$$
Alternatively,  we can define a group law on $\P^1(\R)$,  
viewed as the circle, given by 
$$ G(x,y):=(xy-1)/(x+y)$$
 which one gets by using the Cayley transform\endnote{The Cayley transform $C(x):=\frac{x+i}{x-i}$ gives a bijection of $\P^1(\R)\simeq \R\cup \{\infty\}$ with the unit circle $\{z\in \C\mid \vert z\vert =1\}$. But note that one can also identify $\P^1(\R)$ with the quotient of the unit circle by the symmetry $z\mapsto -z$; one obtains the same group law using $(x,y)$ as homogeneous coordinates in the above formula for the product $ (x_1, y_1) (x_2, y_2)$. One can also use the fact that the circle  ($x^2+y^2 =z^2$ in homogeneous  form) is a rational curve and is isomorphic to one-dimensional projective space by the map $$ (s,t)\mapsto (s^2-t^2,2 st, s^2+t^2)=(x,y,z).
 $$
 One can check that this map gives an isomorphism of $\P^1(\R)$ endowed with the group law given, as above,  by $G(x,y):=(xy-1)/(x+y)$, with the circle with its multiplication law.}.  The point $\infty$  is the neutral element and the inverse of the element  $x$
is simply $-x.$ What is confusing at first is that one cannot imagine how this
can fail to define a group law on $\P^1(\C)$ since the formulas are of a simple
algebraic nature! What happens is that in the real case one never gets an
ill-defined quotient, but this happens for $x=i$ with inverse $-i$ since both terms
$(xy-1)$ and $(x+y)$ vanish. In fact one can see that $G(i,y)=i $ for all $y\neq -i$!
In general  the formula $G(x,y):=(xy-1)/(x+y)$  defines an algebraic group structure 
on $\P^1(K)$ for $K $ a field in which $-1$ is not a square. 
As for a group structure, there is indeed  no natural (that is algebraic) group structure on $\P^1 (\C)$. In fact it can be shown that the  only projective algebraic curves over $\C$  with an algebraic   group structure  are elliptic curves. These can be given as the smooth curves of degree three in the projective plane.

\medskip 
Thus,  we find ourselves exploring  algebraic geometry in various modes, over different domains, akin to different musical keys. Yet, we can push the boundaries further by envisioning a scenario where $x$ and $y$ do not even commute. In this case, we must stretch our imagination to fathom the geometrical implications of the aforementioned equation, thereby allowing algebra to transcend its conventional realm and become a tool for geometry. We can even say we extend our imagination to allow algebra to  become geometry.

\medskip

Algebra, in its essence, can be viewed as an extraordinary and relentless force, akin to a metaphoric ``demon'',  ceaselessly guiding us towards uncharted territories of mathematical exploration. It possesses an inherent ability to transport our understanding to new realms, revealing the intricate relationships and patterns that lie hidden beneath the surface. However, amidst the complexity and abstraction of this algebraic realm, it is the harmonious presence of the angelic discipline of geometry that allows us to grasp the lay of the land in our newly discovered world.
Geometry, acting as a guiding ``angel'',  offers us the means to comprehend and make sense of the structures and configurations that materialize through the application of algebra. It provides the visual and spatial representation, the ability to see and perceive the geometric manifestations of algebraic expressions. By intertwining with algebra, geometry enables us to unlock a deeper understanding of the interconnectedness of mathematical concepts, bridging the gap between the abstract and the concrete.

\medskip 

\medskip 

  \begin{figure}[H]
\begin{center}
\includegraphics[scale=0.4]{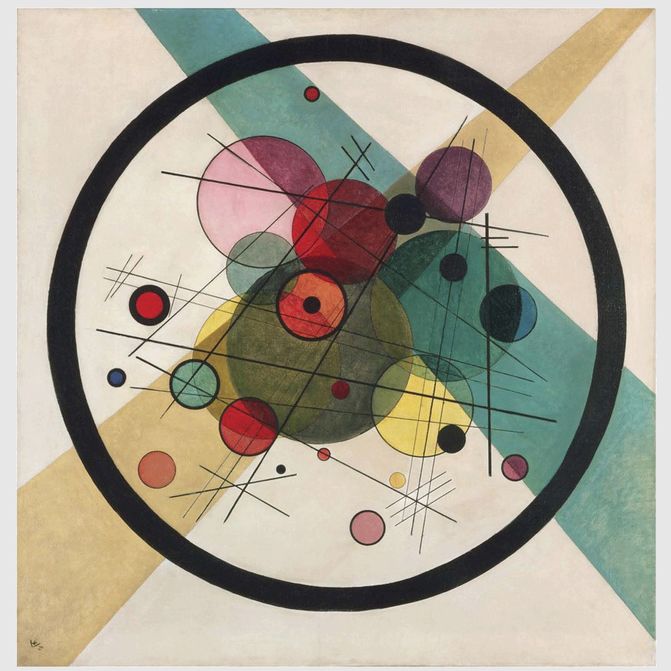}
\end{center}
\caption{Vassily Kandinsky, Circles in a Circle (1923).}
\end{figure}

\begin{quote}
{\it ``Geometricians say that the line is a length without width; and we sceptics, 
cannot conceive a length lacking width, neither in perception nor in speculation.''} \\
---Sextus Empiricus, Against the Physicists, 1, 390--391.
\end{quote}

\begin{quote} 
{\it ``Even in ancient times (the quotation refers to the 2nd century AD), people felt that the 
concept of dimensionality as inevitably an integer is restricted. Step by step, the 
concept of an object which is more voluminous than a line but still akin to a line, 
was being formed (a line having width). Very significantly, for a long period of time, 
this work of thought was wrapped in negative forms, i.e., in the forms of criticism 
of the concepts of one- and two-dimensional objects. This attitude develops vividly 
in the above quotation from Sextus Empiricus."}\\
---The Almighty Chance\footnote{Ya. B. Zeldovich, A. Ruzmaikin, D. D. Sokolov, {\it The Almighty Chance}. World Scientific.}
\end{quote}

In the passage above,   Zeldovich et al.  are  emphasizing that already in antiquity (as Sextus Empiricus reports), people were uneasy with the idea of dimension as a strict integer. The notion arose that a line might still have some “width”,  \ie something between one-  and two-dimensional, and thus the concept of dimension could be more flexible than the rigid integer values of classical geometry. Here again, it is algebra (and analysis) that  leads the way, as we shall see next.

\medskip

In the opening part of this chapter,  we briefly discussed  the idea of a circle, or a curve in general,  in different worlds of numbers. This was possible thanks to an algebraic equation like $x^2+y^2 =1.$   Along the same lines and by way of an example,  let us now take  the algebraization of the notion of  {\it dimension} and see how it can take on new meanings, sometimes totally unexpected, in different contexts.   Euclid in his {\it Elements} talked about points, lines, and surfaces,  and he tried to formulate the idea that  they are zero-, one-, and two-dimensional shapes   respectively.   The {\it Elements} starts, in Book I,  with a list of 23 definitions, 5 postulates, and 5 axioms. The first five definitions are:
\begin{itemize}
\item A {\it point} is that which has no part.
\item A {\it line} is breadthless length.
\item The ends of a line are points.
\item A {\it straight line} is a line which lies evenly with the points on itself.
\item A {\it surface}  is that which has length and breadth only.
\end{itemize}

But there is no indication that  Euclid, or even, long after him and until the 19th century, mathematicians or philosophers anywhere, had any good notion of dimensions higher than three, although d'Alembert, in his \textit{Encyclopédie} article \textit{Dimension}, reports the suggestion that duration could be regarded as a fourth dimension.  In fact in the synthetic framework of geometry pioneered by Euclid it is very hard to conceive   dimensions higher than three. 

\medskip 

This impasse again  was broken  thanks to  Descartes'  introduction of  coordinates  $x, y, z $ for the Euclidean space,  which gave  a new purely algebraic meaning to dimension as the number of   slots we need in order  to {\it effectively label}  a point in space. And now, thanks to this algebraic understanding,  we can  easily go beyond Euclid  and allow  any number of slots, $ x_1, \dots, x_n,$ for any $n$.  So we can talk of 4-dimensional spaces, 5-dimensional spaces, etc., or even  infinite-dimensional spaces for that matter. And let us not forget that we are no longer  forced  to work only with real numbers. We can consider spaces of any dimension over any field or ring even.  So the {\it yoga of algebra} is very powerful and can take us to many different amazing geometries that would otherwise not be accessible to us.

\medskip

When Henri Poincar\'e opened his  paper  entitled  \textit{Analysis Situs} in 1895  with the  following brief prelude, he was not stating the obvious: 
\begin{quote}
{\it ``La G\'eom\'etrie \`a $n$ dimensions a un objet r\'eel; personne n'en doute aujourd'hui. 
Les \^etres de l'hyperespace sont susceptibles de d\'efinitions pr\'ecises comme ceux de l'espace ordinaire, 
et si nous ne pouvons nous les repr\'esenter, nous pouvons les concevoir et les \'etudier. 
Si donc, par exemple, la M\'ecanique \`a plus de trois dimensions doit \^etre condamn\'ee comme d\'epourvue de tout objet, 
il n'en est pas de m\^eme de l'Hyperg\'eom\'etrie."}\footnote{
{\it ``The geometry of $n$ dimensions has a real object; nobody doubts it today. 
The entities of hyperspace are susceptible to definitions as precise as those of ordinary space, 
and even if we cannot represent them, we can nevertheless conceive of them and study them. 
Thus, if mechanics in more than three dimensions must be condemned as lacking any object, 
the same cannot be said of hypergeometry."} Henri Poincaré, Analysis Situs, Journal de l’École Polytechnique, 1 (1895), pp. 1–121. This is Poincaré’s foundational paper introducing the ideas that evolved into modern algebraic topology.
It was later followed by five  supplements (Compléments à l’Analysis Situs) published between 1899 and 1904.}
\end{quote}
 He was, in fact, justifying what in his time was still a bold conceptual idea: not that higher-dimensional spaces, though invisible and hard to imagine, could be treated in a precise way as genuine mathematical realities, which nobody doubted any longer, but that their geometry could be used beyond geometry, in mechanics and analysis, as the prelude's last sentence suggests.

\medskip
The very need for this justification  by Poincar\'e  shows that the use of  a higher-dimensional space, or hyperspace as Poincaré would call it,  beyond geometry was far from self-evident in the late 19th century. Euclidean geometry had for millennia been bound to the three-dimensional world of human perception. The idea of a four-, five-, or $n$-dimensional ``space'' required a profound shift: that geometry is not the study of \textit{visible} forms, but of \textit{relational structures} describable by analytic or algebraic means.

\medskip
Poincar\'e's argument reflects this transition. He concedes that we cannot represent hyperspaces to our senses, but insists that this does not invalidate their study. Just as algebra operates with complex or imaginary quantities that long seemed impossible to visualize yet obey precise laws, so too can geometry extend beyond physical intuition. In this sense, the geometry of $n$-space becomes an abstract \textit{object of thought} rather than an object of vision.

\medskip
Behind this lies a broader philosophical transformation: the emancipation of mathematical existence from physical representation. To say that the geometry of $n$ dimensions ``is real'' is to claim that coherence and consistency within a formal system can serve as a new criterion of reality. Mathematics thus begins to assert its autonomy, a shift that underlies much of 20th-century thought, from Hilbert's formalism to the modern notion of a manifold in topology and physics.
In this brief prelude to his \textit{Analysis Situs}, Poincar\'e is therefore doing more than introducing higher-dimensional topology: he is redefining what it means for something in mathematics to \textit{exist}.

\medskip

But there is much more to the idea of dimension than   what we sketched above, and  again  it all goes through algebra and analysis of one form or another. John von Neumann in his celebrated joint work with Francis Murray on the theory of factors  (briefly discussed in Chapter \ref{Intro} and to be discussed in  more detail  in Chapter \ref{VNRings}) came across factors of type II$_1$ leading to non-integral dimensions. 

\medskip

To understand the discovery of von Neumann, one needs to first reformulate the ordinary dimension of a vector space by involving the understanding of a vector space as a finite projective module over the base field. The advantage of doing so is that the notion of finite projective module makes sense over any ring, including noncommutative rings. One then starts with a type I situation in which the ring is the ring of matrices over the field of complex numbers. One then finds out that the finite projective modules over this algebra of matrices $M_n(\C)$ are labeled by an integer, the number of copies of the simple module $\C^n$ they contain, and that, moreover, this integer can be computed internally as follows. It is a general algebraic fact that, almost by construction, a finite projective module $E$ over a unital algebra is encoded by an idempotent $e$ in matrices over that algebra. And then the notion of dimension is simply given by the trace of this idempotent, which for $M_n(\C)$ is the usual trace and gives the number of copies of $\C^n$.
$$ \dim (E) = \text{Tr} (e). $$ 
 This works perfectly well when one takes as a basic algebra the algebra of matrices, and we recommend that the reader do the exercise
of recovering the usual dimension using this device. But when one goes to the type II situation, which von Neumann and Murray had discovered, so if one considers a factor of type II$_1$, which has a finite trace, then what they discovered is that instead of this trace taking as values on idempotents the set of non-negative integers, what they were getting is a continuous range, namely the dimensions of finite projective modules gave the set of all non-negative real numbers.
 $$ \text{Tr} (e) \in [0, \, \infty).$$  
 In order to see a very important example and build a mental picture of this phenomenon, one needs to understand that the transition from the discrete set of non-negative integers to the set of non-negative real numbers as dimensions, which happens in the theory of factors, is exactly the same as the transition between counting a finite set, as is done for instance when one wants to count the elements of a basis of a vector space, and counting the density of an infinite set\footnote{Connes, Alain, Sur la théorie non commutative de l'intégration. (French) Algèbres d'opérateurs (Sém., Les Plans-sur-Bex, 1978), pp. 19-143, Lecture Notes in Math., 725, Springer, Berlin, 1979.}. To take a concrete example, one can look at the factor of type II$_1$, which comes from the noncommutative torus, which geometrically comes from the Kronecker foliation of the two-dimensional torus which will be dealt with in great detail  in Chapter \ref{NCSpaces}. One understands in this example that to the finite projective module given by a transversal of the foliation, is naturally associated the infinite set of points of intersection of a generic leaf with this transversal. And it turns out that the Murray-von Neumann dimension, which is given by the trace of the corresponding projection, is in fact exactly measuring the density of this infinite set. So this discovery of continuous dimensions led von Neumann to introduce the idea of continuous geometries. What we shall see later in this chapter is that to the very simple axioms of projective geometry in dimension at least three corresponds  an algebraic counterpart, which, in the finite-dimensional, ordinary-dimensional case, will be a division algebra. And what von Neumann succeeded in proving is that when you take a continuous geometry in his sense, there is an algebraic counterpart of which a special case is given by the operators affiliated with a factor of type II$_1$.

\begin{figure}[H]
\begin{center}
\includegraphics[height=220bp]{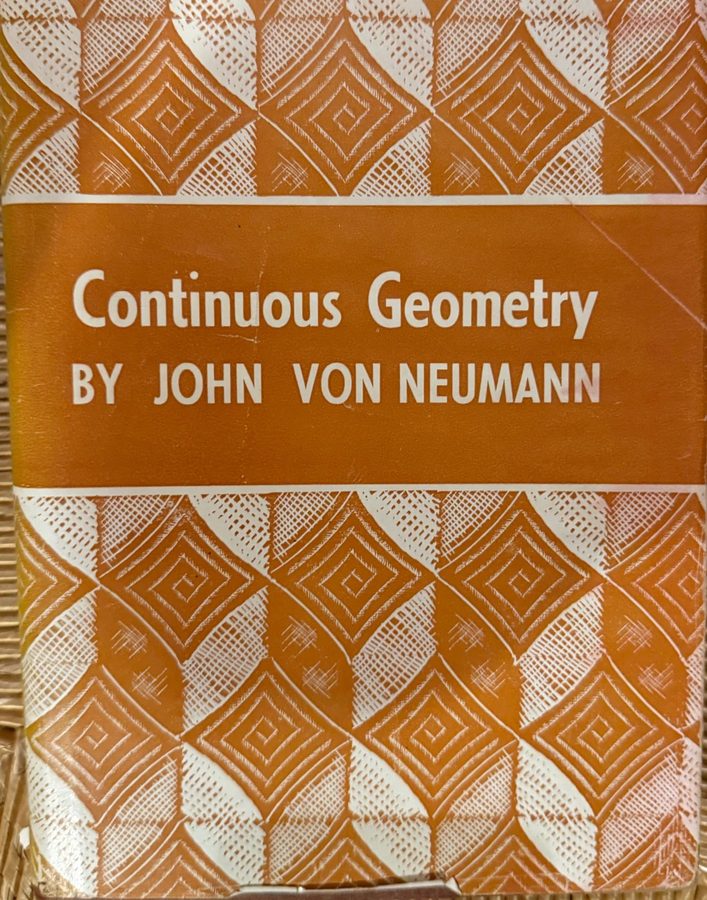}
\end{center}
\caption{Continuous Geometry by John von Neumann. Photograph of the authors' copy.\label{cdimention}}
\end{figure}

\medskip

The evolution of the idea   of dimension  did not stop  at  the continuous dimensions of von Neumann.  In fact noncommutative geometry (see A. Connes, \textit{Noncommutative Geometry}, Academic Press, 1994) refines the idea of dimension using spectral theory and defines a {\it dimension spectrum} for noncommutative spaces in terms of the growth of the eigenvalues  of the Dirac operator $D$ that defines the spectral triple, and the poles of the corresponding spectral zeta function.  
In particular  a noncommutative space can have  many dimensions at the same time.  Moreover this dimension spectrum can contain complex numbers as well.  The {\it dimension spectrum}  covers and generalizes many notions of dimension before it. 
For example Hausdorff and others  found it useful to assign non-integral dimensions to classical but  fractal-type spaces. In  Hausdorff's theory, the dimension  of the Cantor set, a subset of the unit interval, should be $\log2/\log3$.  This Hausdorff dimension can be obtained  as part of the dimension spectrum of the spectral triple  that defines the fractal.\endnote{An operator $D$ with eigenvalues $\pm 3^{k+1}$ for each of the $2^k$ gaps of length $3^{-k-1}$ of the middle-thirds Cantor set, $k\geq 0$, gives
$$\text{Tr}\,|D|^{-s}=\sum_{k\geq 0} 2^{k+1}3^{-(k+1)s}=\frac{2\cdot 3^{-s}}{1-2\cdot 3^{-s}},$$
whose poles are the points $s=\log 2/\log 3+2\pi i n/\log 3$, $n\in\Z$; the real one is the Hausdorff dimension of the Cantor set.}

\medskip 
In the preceding discussion, we tried  to illustrate how the application of algebraic thinking can expand the horizons of geometry and enhance its influence, as observed by d'Alembert. Now, let us get to  Hermann Weyl's critique of algebra, as conveyed in the   quotation  above. It is perhaps not surprising that Weyl expressed such sentiments  about  algebra, given his  views  on the use of coordinates in geometry:  
\begin{quote}
{\it ``The introduction of numbers as coordinates... is an act of violence whose only practical vindication is the special calculatory manageability of the ordinary number continuum with its four basic operations.''}
\end{quote}

Yet Weyl's admonition  raises valid points worth considering. First of all, the introduction of coordinates can indeed be viewed as an act of violence because it  breaks  the inherent symmetry of the object under study.  To better illustrate this concept, let us examine a straightforward, if rather extreme,  example. Consider a finite set with $n$ elements. This has a symmetry represented by the symmetric group  $S_n$  with  $n!$ elements. By imposing a specific order on the elements, such as labeling them as $1, 2, \dots, n$, we effectively break the original symmetries of the set. As a consequence, the newly ordered set exhibits a diminished symmetry, precisely the trivial group consisting of only one element. This symmetry breaking  occurs because the introduction of a `coordinate system' necessitates the labeling of elements in a predetermined order, thereby negating the diverse symmetries present in the original set. In general any subgroup of $S_n$ imposes its own type of symmetry on the original set of points, and vice versa. 

\medskip
Weyl's critique highlights the inherent trade-off involved in utilizing algebraic techniques, particularly the introduction of coordinates. While such an approach facilitates convenient calculations and manipulations within the familiar setting of numbers and symbols, it comes at the cost of sacrificing the rich symmetries that exist in the objects we study. By imposing a coordinate system, we impose a structure that favors specific properties and perspectives while overlooking other potential symmetries and relationships.

\medskip 
This tension between algebraic convenience and the preservation of symmetries underscores the complexities inherent in mathematical investigations. It prompts us to critically examine the choices we make when employing mathematical tools, recognizing that each decision carries consequences and shapes our understanding of the subject at hand. Both d'Alembert's insight into the expansion of geometry through algebraic thinking and Weyl's cautionary perspective on the potential loss of symmetries offer valuable insights into the multifaceted nature of mathematical reasoning and its implications for our comprehension of the world.

\medskip 
Long before Hermann Weyl, Jean-Jacques Rousseau, the renowned 18th-century Genevan philosopher and a contemporary of d'Alembert,  expressed his preference for geometric intuition over algebraic abstraction, illustrating his discomfort with purely symbolic manipulation without visual understanding.
This reflection is found in his autobiographical work, ``Les Confessions". Specifically, it appears in Book VI, where Rousseau recounts his early experiences with mathematics and his inclination towards visual reasoning.

\begin{quote}{\it ``Je n’ai jamais été assez loin  pour bien sentir l’application de l’algèbre à la géométrie.
Je n’aimois point cette manière d’opérer sans voir ce qu’on fait, et il me sembloit que
résoudre un probleme de géométrie par les équations, c’étoit jouer un air en tournant une manivelle. La premiere fois que je trouvai par le calcul que le carré d’un
binôme étoit composé du carré de chacune de ses parties, et du double produit de
l’une par l’autre, malgré la justesse de ma multiplication, je n’en voulus rien croire
jusqu’à ce que j’eusse fait la figure. Ce n’étoit pas que je n’eusse un grand goût pour
l’algèbre en n’y considérant que la quantité abstraite; mais appliquée à l’étendue, je
voulois voir l’opération sur les lignes; autrement je n’y comprenois plus rien.”}\endnote{English translation: ``I never got far enough to truly appreciate the application of algebra to geometry. I never liked this way of operating without seeing what one is doing, and it seemed to me that solving a geometry problem by equations was like playing a tune by turning a crank. The first time I found by calculation that the square of a binomial is made up of the square of each part and twice the product of one by the other, despite the correctness of my multiplication, I refused to believe it until I had drawn the figure. It wasn’t that I lacked a taste for algebra when considering only abstract quantity; but when applied to space, I wanted to see the operation on the lines—otherwise, I understood nothing.”}
\end{quote}

\medskip

Now, let us get to the crux of the matter: the perpetual tension between algebra and geometry, a tension so eloquently described by Hermann Weyl as a fight between the angel of topology and the devil of abstract algebra. It is fascinating to explore how these two branches of mathematics fight for dominance. Comparatively, employing algebraic methods in mathematical pursuits can be likened to the infamous bargain made by Faust with Mephistopheles, a devilish figure. In the legend, retold in Goethe's masterpiece \textit{Faust}, the central figure, Dr.~Faust, relinquishes his soul to obtain boundless knowledge, unaware that the knowledge he acquires will fall short of true understanding and insight. Mephistopheles introduces himself with a chilling candor: “Ich bin der Geist, der stets verneint”.\footnote{“I am the spirit that always denies.”} Likewise, algebra, for all its abstract power, often appears as a force of negation, stripping away the intuitive richness of geometry in favor of formal, symbolic control. The allure is undeniable, but so too is the cost.

\begin{figure}[H]
\begin{center}
\includegraphics[width=0.95\textwidth]{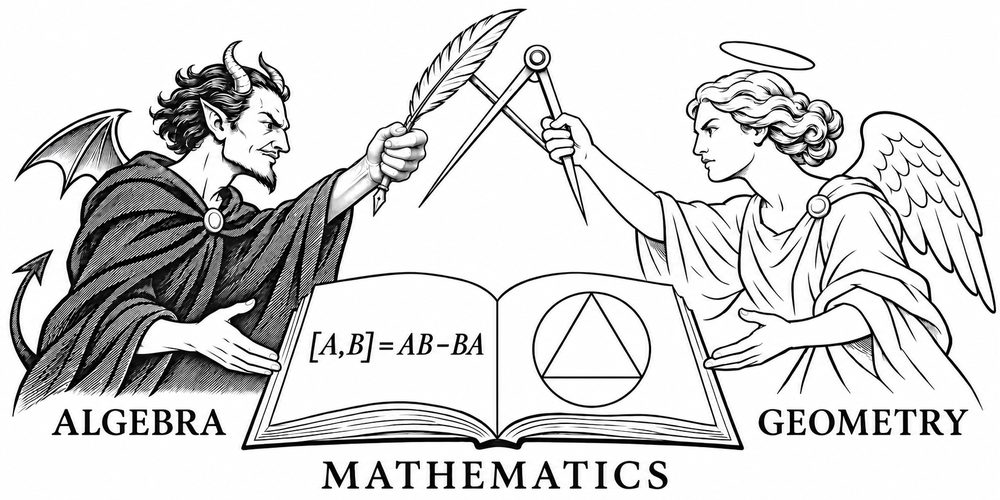}
\end{center}
\caption{The struggle for the soul of mathematics between the angel of geometry and the devil of algebra.}
\end{figure}

\medskip 
Within this context, we perceive that geometric intuition grants us invaluable insights into mathematical notions. It allows us to develop an intuitive understanding of abstract concepts by visualizing and mentally manipulating shapes, figures, and spatial relationships. On the other hand, algebraic manipulations offer us a distinct advantage in terms of power and efficiency in calculations. They  provide us with the means to perform intricate computations, akin to a finely tuned computer program. However, this process often involves blindly manipulating symbols without the immediate connection to concrete visual representations.

\medskip

It is worth noting that algebraic computations,  much like the  steps of a computer program, unfold over time. This stepwise, temporal character is not incidental: it was codified in the early 9th century by the Persian polymath al-Khwarizmi, whose ``Compendious Book on Calculation by Completion and Balancing" systematized solving equations by explicit, sequential procedures (al-jabr and al-muqabala)\endnote{Muhammad ibn Musa al-Khwarizmi (c.\ 780--850), the great Persian polymath of the Abbasid Golden Age, was one of the central figures of the Bayt al-Hikma (House of Wisdom) in Baghdad, where scholars from different cultures gathered to translate, preserve, and expand the scientific knowledge of the ancient world. Working under the patronage of the caliph al-Mamun, al-Khwarizmi contributed to astronomy, geography, mathematics, and the development of the Hindu--Arabic numeral system. His astronomical tables (Zij al-Sindhind) became standard references for centuries, and his revised map of the world helped reshape Islamic and later European cartography. Through the House of Wisdom, he stood at the crossroads of Greek, Indian, and Persian scientific traditions, transforming inherited knowledge into new, systematic frameworks.

\medskip

His most enduring legacy, however, lies in the creation of algebra as an independent discipline. In his influential book \textit{al-Kitab al-mukhtasar fi hisab al-jabr wa-l-muqabala} (``The Compendious Book on Calculation by Completion and Balancing,'' c.\ 830), al-Khwarizmi introduced a methodical, step-by-step treatment of linear and quadratic equations, establishing algebra not merely as a set of procedures but as a general science of solving equations. He classified equations into types, solved them geometrically and arithmetically, and offered rules for transforming expressions---what we now call ``completion'' and ``balancing.'' The very word \textit{algebra} comes from \textit{al-jabr} in his title, and the word \textit{algorithm} derives from the Latinized form of his name, \textit{Algorismi}. In this sense, al-Khwarizmi stands not only as a founder of algebra but as one of the architects of algorithmic thinking in the medieval and modern worlds.
}. From his Latinized name, Algorismi, we get the very word algorithm, signaling that algebra advances by ordered moves from input to output. By contrast, geometric intuition often arrives almost
 instantaneously, like a flash of insight, when a configuration becomes transparent. In such moments we feel a sudden clarity, as if the underlying structure had revealed itself at once, whereas algebra, in al-Khwarizmi’s spirit, persuades us through deliberate, verifiable steps. This  aspect of the relationship between algebra and geometry is well suggested by a remark of Jorge Luis Borges where his  narrator attempts to describe his vision of the Aleph, a point in space from which one can see the entire universe simultaneously. Geometry often presents itself as a simultaneous whole, whereas algebra, like language, unfolds step by step. In this spirit, one may read Borges' observation with  language replaced by algebra:
\begin{quote}
{\it ``What my eyes beheld was simultaneous, but what I shall now write down will be successive, because language is successive."}\\
---Jorge Luis Borges, {\it The Aleph}, translated by Norman Thomas di Giovanni
\end{quote}

\medskip 
In summary, the tension between algebra and geometry persists, as each possesses distinct advantages and limitations. While algebra offers us computational power and the ability to navigate complex calculations, geometry grants us immediate insights and intuitive understanding. Both approaches are essential to the vast landscape of mathematics, enabling us to explore its intricacies from different perspectives and ultimately expand our knowledge of the universe's underlying principles.

\medskip

It is essential to bear in mind that the history of mathematics, from its inception to the present day, can be portrayed as a captivating narrative that showcases a continuous interplay of competition and collaboration between algebra and geometry. This dynamic interaction between the two disciplines has fostered a creative tension that has fuelled the work  of mathematicians, physicists, and philosophers over the course of centuries. It is within this tension that profound discussions concerning the nature of space have unfolded, with each discipline expanding its meaning and pushing the boundaries of understanding.

\medskip

In the forthcoming sections, we shall trace  some of the prominent threads woven through the evolving relationship between geometry and algebra. Our objective is to explore how these two fields have influenced and shaped one another, ultimately leading to the development of modern concepts such as {\it noncommutative space}  and {\it spectral shape}, which form the cornerstone of noncommutative geometry. Looking back at this relationship, we can appreciate the intricate connections that have emerged over time.

\medskip

A very striking instance of the interplay between geometry and algebra will be discussed in this chapter. Geometric intuition provides us with the extraordinarily simple axioms of projective geometry. We are  here  on  entirely geometric ground and, as we shall explain, in fact, the role of perspective in paintings cannot be ignored in the elaboration of projective geometry. So one could easily think that this is an instance where geometry reigns supreme and that it would be very difficult for algebra to compete with such clarity and self-evidence. But as we shall see, in many ways we shall witness the victory of algebra in this matter. And this will be obtained by the coordinatization theorem which allows one to associate to a given projective geometry of dimension at least three, an algebraic counterpart of rare beauty. This algebraic counterpart is a skew field, a field not necessarily commutative. And somehow the simplicity of the axioms of projective geometry 
enforces  the use of noncommutative fields, namely division algebras. This is just because forcing this coordinatization ring to be commutative, which is equivalent to forcing the validity of Pascal's theorem, would be like adding a new axiom and complicating the simplicity of the geometric understanding. So in this instance, as we shall see, not only does algebra take revenge, but by focusing on division algebras, it opens a totally new territory, one  that was in particular advocated and explored by Emmy Noether in her insight into number theory.

\medskip 
To  start, we shall first turn our attention back to the ancient Greek mathematician Pythagoras, recognizing that his ideas laid   the foundation for the developments  that followed. By examining the teachings of Pythagoras and his followers, we can trace the initial seeds of the algebraic-geometric connection  that has persisted throughout mathematical history. From there, we will journey through the ages, encountering the brilliant minds who engaged in the discourse surrounding space and its mathematical representation.
By understanding the historical development,  we hope to  gain a deeper appreciation for the modern advancements and the profound impact they have had on our understanding of space and its inherent structure.

\section{All is number }
\begin{quotation}
 \noindent {\it ``God made the integers, all else is the work of man."}\\
 ―  Leopold Kronecker\footnote{In a lecture for the Berliner Naturforscher-Versammlung (1886). Original German: Die ganzen Zahlen hat der liebe Gott gemacht, alles andere ist Menschenwerk.}
\end{quotation}
 It is worthwhile to compare Kronecker's assertion with the Pythagorean  dictum   that {\it All is Number.}  This phrase  serves as the fundamental principle underlying not only natural sciences but also mathematics as a whole and is credited to Pythagoras himself, who lived from about 570 BC to about 495 BC.  The first question is: what does this enigmatic phrase truly mean?
At first glance  the slogan appears to comprise only three simple words: {\it ``All",  ``is"} and  {\it ``Number",}  of which we all have an idea. Yet, it is crucial to recognize that the meaning of these words has undergone a continuous evolution throughout history, gradually encompassing larger and more diverse aspects of human experience. Humans have been busy creating new numbers all the time  and that is how we grasp Kronecker's edict when he said ``all else is the work of man". This evolution persists to this day and will undoubtedly continue into the future. With each passing generation and each era, a new  interpretation and understanding of this Pythagorean  slogan emerges, reflecting the contextual backdrop of its time. Nonetheless, the core essence and value of the dictum remain  essentially unchanged, and it is precisely this enduring essence that we shall try  to explore and elucidate here.

\medskip

In the realm of modern geometry, this slogan signifies the revelation of a profound duality that lies at the core of mathematics, establishing a deep  connection between geometry and algebra as we discussed briefly in the Introduction. For contemporary mathematicians and physicists, the term  ``number" encompasses any algebraic system that permits the manipulation of symbols, not just integers, or real, or complex numbers, but also  abstract concepts  like an algebra of operators,  or, say,  a ``monoidal category"  for that matter. In fact anything that comes under the guise of algebraic structure   these days. On the other hand, ``all" encompasses the entirety of geometry, regardless of whether it is commutative or noncommutative. 

\medskip 
However, let us not   hastily leap ahead and instead retrace our steps to the very beginning. It is crucial to thoroughly revisit the fundamental aspects that underpin this intricate relationship between ``All" and ``Number" before going  deeper into their profound implications.

\medskip 

The Pythagoreans had a distinct understanding of the concept of   Number.  To them, Number  meant  both positive integers and positive  rationals, although some historians doubt that they regarded  rational numbers  as bona fide numbers.  Numbers like zero,  negative numbers,  or irrational numbers were  unknown  to them,  at least up to some point, but more about this later.  

\medskip

\begin{figure}[H]
\begin{center}
\includegraphics[scale=0.8]{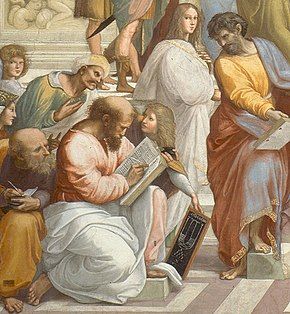}
\end{center}
\caption{Pythagoras depicted in Raphael's fresco {\it The School of Athens,} Vatican.\label{Pythagoras}}
\end{figure}

\medskip 

For Pythagoreans,  the term ``All" meant  everything that fell within the realm of human experience. This included various  things  such as geometric figures, the celestial motions of heavenly bodies, and even music. One of the Pythagoreans' most innovative ideas was the belief that there was a profound connection between the perception of music and rational numbers. They posited that harmony and musical  intervals adhered to a mathematical pattern that was based on rational numbers. This notion establishes a direct link between the Pythagoreans and modern times, particularly in relation to the idea of the spectrum.
 The modern theory of sound and the wave equation, in essence, support the fundamental principles postulated by the Pythagoreans regarding music. This alignment further underscores the enduring relevance of the Pythagoreans' ideas, as they continue to resonate with our understanding of music in the present day.

 \medskip

The Pythagorean scale is based on the idea that simple numerical ratios between string lengths result in consonant and pleasant musical intervals.
 When the length of the string is halved, the pitch of the sound produced is an octave higher. If the string is divided into a 2:3 ratio, the resulting interval is a perfect fifth, and a 3:4 ratio creates a perfect fourth.
Pythagoreans divided  the octave into a series of steps based on the concept of the fifth.  The Pythagorean scale is constructed by stacking perfect fifths (frequency ratio 3:2) and then transposing the notes within a single octave (ratio 2:1). This process is known as   the  ``cycle of fifths."
Thus by employing the powers of 3/2 as a basis, they obtained a set of rational numbers that represent the intervals within the scale.
The intervals in the Pythagorean scale are as follows:
$$ 1\quad 9/8 \quad 81/64 \quad 4/3 \quad 3/2 \quad 27/16 \quad 243/128 \quad 2.$$
Let us explain these numbers. 

\begin{itemize}
\item \textbf{1}: This represents the fundamental pitch or tonic note of the scale.
\item \textbf{9/8}: This interval, known as the major second, represents a whole step from the tonic. It is obtained by ascending two perfect fifths and reducing by an octave ($(3/2)^2 / 2$).
\item \textbf{81/64}: The major third, another important interval, is obtained by ascending four perfect fifths and reducing by two octaves ($(3/2)^4 / 4$).
\item \textbf{4/3}: This represents the perfect fourth. Unique among these intervals, it is obtained by descending one perfect fifth from the tonic and adjusting up an octave ($(2/3) \times 2$).
\item \textbf{3/2}: The perfect fifth, considered a consonant interval, is the foundational ratio from which the rest of the Pythagorean scale is derived.
\item \textbf{27/16}: This interval, known as the major sixth, is obtained by ascending three perfect fifths and reducing by an octave ($(3/2)^3 / 2$).
\item \textbf{243/128}: The major seventh, another significant interval, is obtained by ascending five perfect fifths and reducing by two octaves ($(3/2)^5 / 4$).
\item \textbf{2}: This represents the octave, which is a doubling of the fundamental frequency.
\end{itemize}

\medskip 
An intriguing consequence of Pythagorean tuning is the Pythagorean comma. This small pitch discrepancy arises because stacking twelve perfect fifths does not precisely equal seven octaves. Mathematically, this is represented as:
\[
\left(\frac{3}{2}\right)^{12} \neq 2^7.
\]

The difference between these two quantities, approximately 23.46 cents, is known as the Pythagorean comma. This slight inconsistency necessitates tempering  certain intervals to maintain the overall coherence of the tuning system.

\medskip 

For centuries, the Pythagorean scale remained unchallenged as the predominant tuning system in Western music. However, during the Renaissance the Pythagorean scale gave way to meantone temperament, and equal temperament prevailed later, from the 18th century on. The equal temperament scale divides the octave into twelve equal steps, allowing for more flexible and versatile musical compositions.

\medskip 

\begin{figure}[H]
\begin{center}
\includegraphics[scale=0.6]{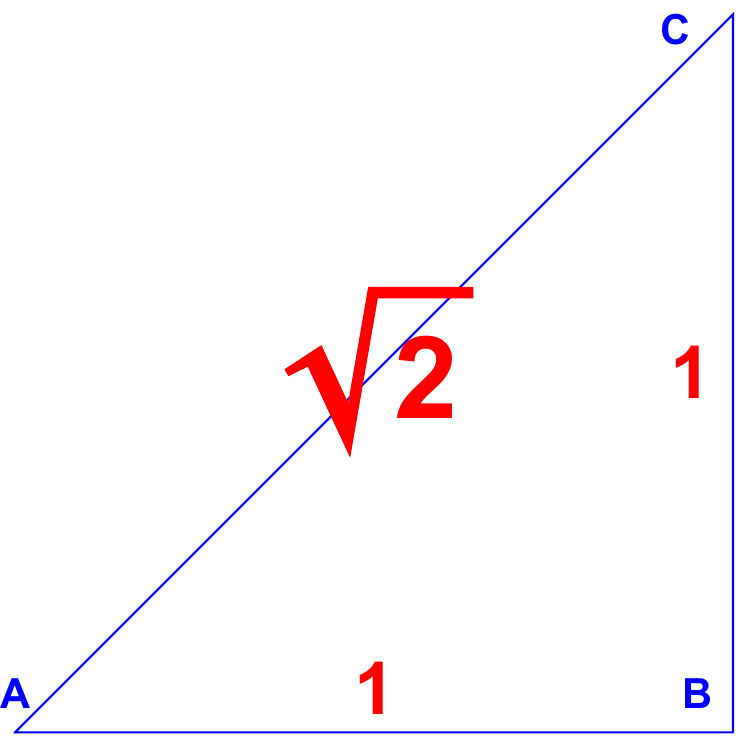}
\end{center}
\caption{The first irrational number. \label{irrational} }
\end{figure}

Interestingly, the reliance of Pythagoreans on rational numbers to codify  everything in the universe faced a significant challenge not from  music but  from the field of geometry, which was also explored by Pythagoreans. The Pythagorean theorem, which states that the square of the hypotenuse of a right triangle is equal to the sum of the squares of the other two sides, demonstrated the existence of irrational numbers. These irrational numbers, such as the square root of 2, could not be expressed as ratios of whole numbers, posing a contradiction to the Pythagorean reliance on rational  numbers in their philosophy. 
Thus, the Pythagoreans, who staunchly believed in the principle that  ``all is number," were faced with a profound challenge to their philosophy. Despite their unwavering conviction, they encountered phenomena within the universe that defied numerical representation based on their existing ideas about numbers.  
The crux of their predicament emerged when Hippasus of Metapontum, around 500 BC, made a groundbreaking discovery.  The myth has it that he found that the length of the diagonal of a square is not ``commensurable" with its side, indicating that rational numbers alone were insufficient for describing geometric relationships. This revelation struck at the very core of Pythagorean doctrine, as it challenged their fundamental beliefs about the nature of numbers and their applicability to the physical world.

\medskip 
According to legend, the Pythagoreans were deeply disturbed by this revelation, and in an attempt to suppress the dissemination of this unsettling information, they resorted to extreme measures. They ordered Hippasus to be drowned, thus silencing his voice and preventing the spread of what they considered to be heretical knowledge.

\medskip

In retrospect, such an extreme reaction may appear appalling, but it serves as a stark reminder of the lengths to which people often go to preserve a particular dogma. Even in contemporary times, we witness instances where individuals and institutions fiercely protect their cherished beliefs, sometimes resorting to extreme actions to maintain  their worldview. This story  serves as a cautionary tale, highlighting the potential dangers of dogmatism and the resistance to accepting new ideas that challenge established paradigms.

\medskip

Gradually a more subtle approach emerged as a potential solution to the conundrum presented by the motto  ``all is number." This approach involved reinterpreting the concept of ``number" to encompass entities beyond what had traditionally been understood as number. It entailed expanding the definition of  ``number" to include mathematical constructs such as irrational numbers like  $\sqrt{2}$. Over time, this reinterpretation gained traction and eventually became the prevailing perspective. Historical evidence supports the existence of this shift even as far back as Euclid's renowned work, {\it Elements}. In Book X,  which is believed to be based on the work of    Theaetetus of Athens, Euclid  presents a theory of ``incommensurable ratios." This theory was a remarkable and sophisticated endeavor, though incomplete,  aimed at reconciling the presence of irrational numbers within the realm of geometry. In fact the theory of proportions of Book V, attributed to Eudoxus of Cnidus, came very close to defining a real number as a {\it cut} in the set of rational numbers. This  idea  inspired Dedekind  centuries later. One of Plato's dialogues is named  after
Theaetetus.  In this dialogue, in the course of a discussion with Socrates,    Theaetetus states the  theorem that the square root of any natural number which is not a perfect square is  irrational.

\medskip 

Theaetetus’     theory of  incommensurable ratios, while influential, fell short in providing a complete understanding of irrational  numbers. Over the course of two millennia, mathematicians tried  to construct a comprehensive 
framework, the theory of real numbers. The culmination of these efforts came in the 1870s with the works of Heine,  Dedekind and Cantor, solidifying the theoretical foundation of real numbers. This landmark achievement effectively reunited numbers with Euclidean geometry, bridging a long-standing divide and paving the way
for Hilbert's reformulation of Euclidean geometry in a truly axiomatic form for the first time.\footnote{Hilbert, {\it Grundlagen der Geometrie (The Foundations of Geometry)}, 1899.}

\section{A gift from the  angel of geometry to the devil of algebra}

\begin{quote}
{\it ``Yet there have been and still are geometricians and philosophers, and even some of the most distinguished, who doubt whether the whole universe, or to speak more widely the whole of being, was only created in Euclid's geometry; they even dare to dream that two parallel lines, which according to Euclid can never meet on earth, may meet somewhere in infinity."} \\
―  Fyodor Dostoevsky,   {\it The Brothers Karamazov}, translated by Constance Garnett
\end{quote}

Geometry is  the science of measurement of {\it shapes} and {\it forms} broadly conceived. Thus  we  should expect  that our understanding of geometry would change, if the medium for which it is designed, that is, the very forms and shapes that geometry  tries to measure and quantify,  changes. The abstract medium which mathematicians call {\it space} is the playground of geometry. The two concepts of space and geometry go hand in hand and we  cannot conceive one without the other. Any kind of space needs its particular geometry in order to be understood.

\medskip 

Now as the Greek roots of the word suggest, geometry literally means measurement of the earth.  Influenced by this idea, the geometry of Euclid is the geometry of a two- or three-dimensional  flat affine space equipped with a  yardstick. This allowed Euclid to define lengths of  segments of straight lines and area and volume of simple geometric figures  like polygons and polyhedrons, as well as angles, with relative ease.  Euclidean geometry was later axiomatized,  first by Hilbert in 1899 (completed by his axiom of completeness in 1900) and then  in the 20th century,  in the concept of  Euclidean affine space, or a Euclidean vector space if we break the symmetry of the space and assume it has an origin.  Earlier  in the 19th century,  in Felix Klein's {\it Erlangen Program}, Euclidean geometry  was  recognized as the study of those properties of space that are invariant under the Euclidean group of motions. 

\medskip 

The Erlangen Program, proposed by Felix Klein in 1872, marked a profound shift in the foundations of geometry. Rather than classifying geometries by the nature of their objects,   such as points, lines, or planes, Klein proposed a unifying framework in which geometries are distinguished by their groups of symmetries. In this view, each geometry studies the properties of figures that are invariant under a particular transformation group. For example, Euclidean geometry corresponds to the group of rigid motions (isometries), projective geometry to the projective transformations, and so on. This approach not only clarified the relationships among various geometries but also linked geometry to the emerging field of group theory, especially Lie groups. The Erlangen Program thus anticipated much of the modern structural and symmetry-based thinking in mathematics and theoretical physics, and remains a cornerstone in the conceptual development of geometry.

\medskip 

As we shall see in a forthcoming chapter, Riemann’s approach to geometry, presented in his 1854 habilitation lecture, opened an entirely new horizon by grounding geometry in the notion of a manifold equipped with a metric tensor. His vision emphasized the local structure of space through the concept of curvature, providing a framework that could accommodate not only Euclidean and non-Euclidean geometries, but an infinity of possible ``worlds,” each defined by its intrinsic metric properties. 
In contrast, Felix Klein’s Erlangen program of 1872 sought to unify the diverse geometries that had proliferated in the 19th century by shifting the emphasis from metrics to symmetry. Klein proposed that each geometry should be characterized by a group of transformations under which its fundamental properties remain invariant. Projective geometry, Euclidean geometry, and non-Euclidean geometries thus appear as special cases distinguished by their transformation groups. This program gave geometry a powerful conceptual unification, framing it in the language of group theory, and influenced the subsequent development of modern mathematics, including representation theory and the study of algebraic structures.

\medskip 

Both approaches have lasting merits. Riemann’s metric viewpoint connects geometry to analysis and physics, grounding it in curvature, geodesics, and measure, while Klein’s program clarifies the structural unity of geometries by their invariants under symmetry groups. Together they represent two complementary visions: Riemann revealing the richness of local structure and Klein providing the unifying perspective of symmetry. The Erlangen program, in particular, remains a guiding principle in modern mathematics, reminding us that geometry is not only about measuring space but about understanding the invariances that shape its laws. Let us now go  back to Renaissance Italy, where the experiments of Brunelleschi and the writings of Alberti on perspective, followed by the geometric insights of Piero della Francesca, transformed the painter’s quest for depth into the foundations of projective geometry, an artistic revolution that would later blossom into one of the central branches of modern mathematics.

\medskip 

\begin{figure}[H]
\begin{center}
\includegraphics[scale=4]{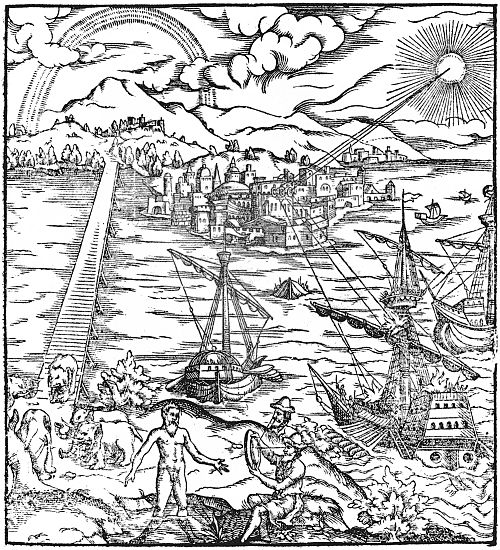}
\end{center}
\caption{Front page of the {\it Opticae Thesaurus}, published in 1572 by Friedrich Risner. It   included the first printed Latin translation of Alhazen's {\it Book of Optics. }The illustration depicts  many examples of optical effects  including perspective effects, the rainbow, mirrors, and refraction. (Source:  Wikipedia)}
\end{figure}

The Renaissance was a period of profound intellectual and artistic transformation in Europe, marked by a renewed interest in the classical knowledge of Greece and Rome. Among the many advancements during this period, the development of {\it linear perspective in painting} and the theory of perspective stand out. Let us quickly review  the contributions of Filippo Brunelleschi to the development of perspective in Renaissance painting and the parallel advancements in projective geometry by Girard Desargues. In this regard one should not forget the earlier contributions. Central to this story is the polymath Ibn al-Haytham (Latinized as Alhazen), whose {\it Kitab al-Manazir} (Book of Optics) fundamentally redefined the understanding of vision, light, and perception. Instead of the prevailing view that vision results from rays emitted by the eye, Alhazen (c.\ 965-c.\ 1040)  advanced a revolutionary model based on empirical observation and geometric reasoning, in which sight occurs through light traveling in straight lines from external objects into the eye. This shift laid the theoretical groundwork for a mathematically  coherent theory of perspective, centuries before its formulation in Renaissance Europe.\endnote{
The traditional narrative of perspective in art often begins in Renaissance Florence, celebrating figures like Brunelleschi and Alberti as its originators. However, this  account overlooks the deeper and earlier intellectual roots of perspective theory that trace back to the so-called  Islamic Golden Age, particularly to the Arab science of the 10th and 11th centuries. 
\medskip

In  {\it Florence and Baghdad: Renaissance Art and Arab Science,} Hans Belting  argues that the mathematical principles of perspective were first developed not in the art studios of Florence but in the intellectual milieu of Baghdad’s scientific tradition. While Florentine artists applied perspective as a tool for visual realism and spatial illusion, Alhazen approached it as a rigorous inquiry into the geometry of vision and the behavior of light. Belting suggests that the Renaissance adoption of perspective was not a pure invention but an act of cultural transmission—translating the scientific vision theory of the Islamic world into the visual language of Western art. This reorientation of perspective’s history underscores a broader pattern of cross-cultural intellectual exchange and challenges the insularity of Western art history’s canonical narratives.}

\medskip

Filippo Brunelleschi (1377-1446), an Italian architect and engineer, is credited with the first formulation of linear perspective, a technique that revolutionized the way space and depth were depicted in art. Before Brunelleschi, medieval art often lacked a coherent representation of three-dimensional space. Brunelleschi's experiments and subsequent demonstration of perspective around 1420 provided artists with a systematic method to create the illusion of depth on a flat surface.

\medskip 
Brunelleschi's most famous experiment involved painting the Baptistery of Florence as seen from the doorway of the cathedral. He is thought to have used a grid system to accurately translate three-dimensional space onto the two-dimensional plane of the painting. By doing so, he established the concept of the vanishing point, where parallel lines appear to converge in the distance, mimicking the way the human eye perceives space.

\begin{figure}[H]
\begin{center}
\includegraphics[scale=0.2]{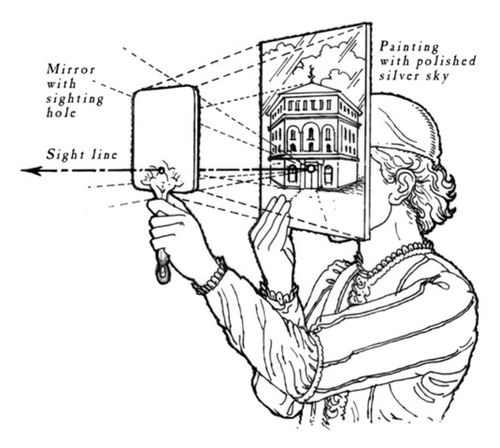}
\end{center}
\caption{Brunelleschi and the discovery of linear perspective}
\end{figure}

This method can be mathematically described using similar triangles and the principles of geometry. If we consider a scene with objects aligned along a set of parallel horizontal lines receding from the viewer, these lines will appear to converge at a point on the horizon, known as the vanishing point. 
\medskip

Brunelleschi's principles were later formalized and expanded by Leon Battista Alberti in his treatise \textit{De Pictura} (1435), which further disseminated the techniques of linear perspective to artists throughout Italy and beyond. The application of linear perspective allowed artists to create realistic depictions, with objects appearing smaller as they receded into the distance.
Artists manipulated perspective to guide the viewer's gaze, create depth, and evoke a sense of realism. Through techniques such as foreshortening, vanishing points, and horizon lines, paintings achieved a spatial illusion that brought viewers into the depicted scenes.

\begin{figure}[H]
\begin{center}
\includegraphics[scale=3]{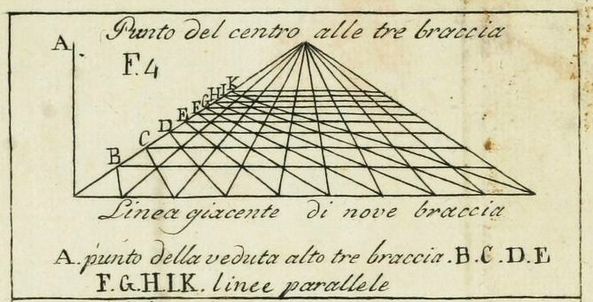}
\end{center}
\caption{Alberti's diagram showing perspective lines leading to a {\it vanishing point} }
\end{figure}

\medskip 

\begin{figure}[H]
\begin{center}
\includegraphics[scale=0.9]{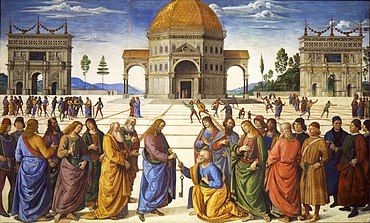}
\end{center}
\caption{Delivery of the Keys, Pietro Perugino c.\ 1481-1482. Sistine Chapel, Vatican.\label{perspective} }
\end{figure}

Girard Desargues (1591-1661), a French mathematician and engineer, made significant contributions to the field of projective geometry, which can be seen as an extension of the principles of perspective developed during the Renaissance. Projective geometry is concerned with the properties of figures that remain invariant under projection, such as collinearity and concurrency.

\medskip 
Desargues' most notable work, \textit{Brouillon project d'une atteinte aux événements des rencontres du cône avec un plan} (1639), laid the foundations for projective geometry. One of his key contributions is Desargues' Theorem, which states that two triangles are in perspective axially if and only if they are in perspective centrally. One half of this theorem can be stated as follows:

\medskip 
\begin{centering}
\textit{If two triangles are such that the lines joining corresponding vertices are concurrent, then the intersections of corresponding sides are collinear} (the converse is the dual statement).
\par\end{centering}

\medskip 
Mathematically, if we have two triangles \(ABC\) and \(A'B'C'\) in the projective plane (points at infinity included, as we explain below), with distinct corresponding sides, and the lines \(AA'\), \(BB'\), and \(CC'\) meet at a point, then the points of intersection of the pairs of corresponding sides \(AB\) and \(A'B'\), \(BC\) and \(B'C'\), \(CA\) and \(C'A'\) are collinear.
This theorem is a cornerstone of projective geometry and demonstrates the  deep connections between geometry and perspective. Desargues' work provided a more abstract and generalized framework for understanding perspective, which was essential for the later development of geometry.  His theorem will play a crucial role in the next section.

\medskip 

The advancements in perspective by Brunelleschi and the development of projective geometry by Desargues highlight the interplay between art and mathematics from the Renaissance to the 17th century. Brunelleschi's practical experiments in creating realistic space on a flat surface were paralleled by mathematical formalizations that provided a theoretical foundation for these artistic techniques.
This period exemplifies how the collaboration between artists and mathematicians can lead to significant breakthroughs in both fields. The principles of perspective not only enhanced the realism and depth of Renaissance painting but also spurred the development of new mathematical theories that have continued to influence modern geometry.

\begin{figure}[H]
\begin{center}
\includegraphics[scale=0.45]{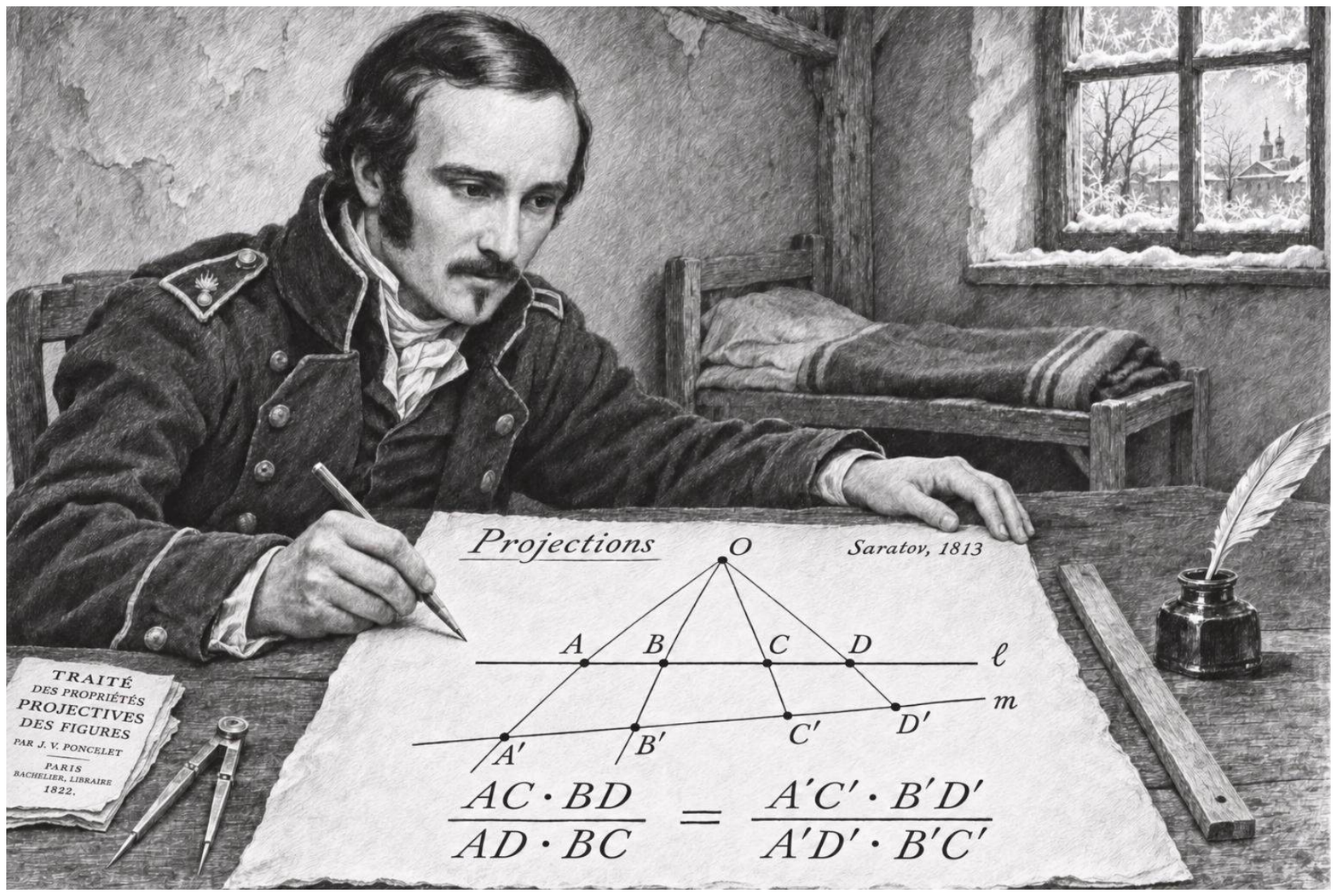}
\end{center}
\caption{The founding  text of projective geometry, \textit{Trait\'e des propri\'et\'es projectives des figures},  was conceived by Jean-Victor Poncelet during his imprisonment as a military 
officer in the French Army in Saratov, Russia, in the years 1813–1814,  and was published in Paris in 1822.  }
\end{figure}

\medskip

As  we saw,  with the discovery  of the technique of {\it perspective} in painting,  a new type of  geometry  started to emerge  in the 17th century that was devoid of length.  Finding a theoretical foundation for perspective was certainly  in the mind of the founders of the new geometry, but the motivation also came from within  mathematics itself.  
What happened was that  mathematicians noticed that  it looked like something   was  missing from the affine space of Euclidean geometry. For example, when   \'{E}tienne B\'{e}zout (1730-1783) tried to prove  his theorem that algebraic plane curves of degrees $m$ and $n$  which have no common components intersect each other in $mn$ points,\footnote{One has to count multiplicities as well. B\'{e}zout's  theorem was essentially stated by Newton in the proof of Lemma 28 of the first book of his {\it Principia} (1687).}  he noticed two things: that he 
had to work over the complex numbers, which is clear enough, and  he had to assume the  curves are in  so-called `general position' to avoid the situation where  some of their intersection points are at infinity. It was  then understood that to get a general statement,  one has to work  over a new space,  the {\it complex projective plane,}
which means one  has to complete the affine plane by adding points at infinity. This led to the idea of a {\it projective plane.} Now in a projective space  all points are considered on the same footing including points at infinity. Projective transformations, unlike isometries of the Euclidean space, can send points at infinity to  any other point. This in particular implied that notions like Euclidean length or angle do not have an invariant meaning in a projective space.  This is how projective geometry was born   and  formalized by the French mathematician Jean-Victor Poncelet (1788-1867) in the 19th 
century, about which  we shall say  more in the next section.

\medskip 

As indicated earlier in this chapter,  several beautiful  theorems of projective geometry (Pappus's hexagon theorem, Desargues' theorem, Pascal's theorem on a hexagon inscribed in a conic) were already discovered by Pappus of Alexandria (fl.\ c.\ 320 AD), Girard Desargues (1591-1661) and  Blaise Pascal (1623-1662), long before the idea of a projective space  was  fully understood in the 19th century. Our interest in projective geometry, as we shall  explain  in the next section,  is in the fact that projective spaces in dimensions at least  3  give rise to possibly noncommutative algebras, in fact to skew fields.

\medskip 

An easy way to access a first variant of projective geometry comes naturally from the prehistory of photography. Long before photography was invented, there existed a device called the pinhole camera which played a similar role though in a much less practical manner. The {\it Camera Obscura}, Latin for ``dark chamber," is an optical device that dates back to antiquity, with early descriptions by Chinese philosopher Mozi and Greek philosopher Aristotle. This device consists of a darkened room or box with a small hole or lens on one side, through which light enters to project an inverted image of the outside scene onto a surface inside. During the Renaissance, the Camera Obscura was refined and used by artists to study light and perspective. Notably, Leonardo da Vinci detailed its workings in his notebooks, recognizing its potential for accurately capturing the proportions and details of the natural world.

\medskip 
In the realm of painting and perspective, the {\it camera obscura} played a pivotal role by allowing artists to achieve a greater degree of realism and precision in their work. By projecting a scene onto a canvas or paper, artists could trace the outlines and capture intricate details with accuracy, helping artists apply linear perspective and foreshortening. This tool, which artists like Johannes Vermeer may have used, could help them create meticulously detailed and proportioned interiors. The Camera Obscura thus bridged the gap between art and science, enhancing the ability of artists to render the three-dimensional world on a two-dimensional surface with convincing depth and realism.

% \begin{figure}[H]
% \begin{center}
%\includegraphics[scale=0.7]{cameraobscura1.png}
%\end{center}
%\caption{Camera obscura.\label{camera} }
%\end{figure}

\begin{figure}[H]
\begin{center}
\includegraphics[scale=0.3]{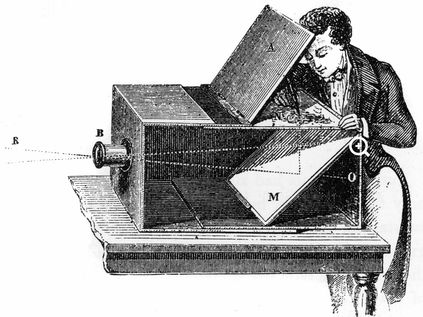}
\end{center}
\caption{Camera obscura.\label{camera1} }
\end{figure}

\section{The devil of algebra at work}
\label{Projective}
\begin{quotation}
\noindent {\it ``Projective geometry has opened up for us with the greatest facility new territories in our science, and has rightly been called the royal road to our particular field of knowledge."} \\
―  Felix Klein
\end{quotation}

We shall explain how one can deduce from the remarkably simple axioms of projective geometry, assuming that the dimension 
is greater than or equal to  three, that there is an underlying algebraic object called a skew field secretly governing the geometry. We describe this very classical result to entice the readers to think on their own and we shall not give the detailed proofs but rather try to describe the underlying ideas.  
The Veblen-Young axioms of projective geometry are remarkably simple.  Let us recall them. A projective geometry is given by a set $P$ (of points) and a
family $\cL$ of subsets $L$  of $P$. The elements
$L\in \cL$ are called lines. The three axioms are the following:
  \begin{enumerate}
    \item[$\P_1$] Two distinct points $x,y$ determine a unique line $L(x,y)$ \ie
    $$
\forall x\neq y\in P \,, \exists ! \,L\in \cL\,,\ x\in L\,,\ y\in L.
    $$
    \item[$\P_2$] If $w,x,y,z$ are 4 distinct points of $P$ then    
$$ L(y,z)\cap L(w,x)\neq \emptyset \Rightarrow L(x,z)\cap L(w,y)\neq \emptyset.
    $$
    \item[$\P_3$] Any line contains at least three points.
      \end{enumerate}
The simplest example is that of the Fano plane  depicted below. It is a projective plane with 7 points where each line has  exactly 3 points. The circle represents the line at infinity. 
\begin{figure}[H]
\begin{center}
\includegraphics[scale=0.4]{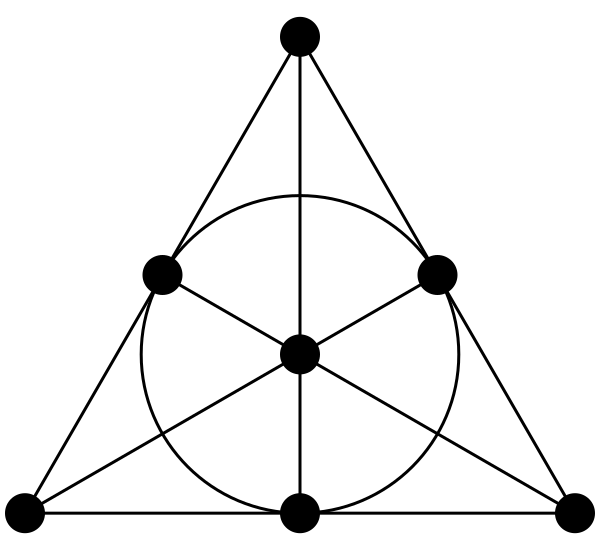}
\end{center}
\caption{The   Fano plane $\mathbb P^2(\F_2)$\label{galois} }
\end{figure}
These axioms are still true if we replace $P$ by a {\em subspace}, \ie 
 a subset $V$ such
that
$
   \forall x\neq y\in V, \ L(x,y)\subset V.
$
The intersection
of all the subspaces containing a subset $F\subset P$ is
the subspace $\vee F$
 generated by $F$.  We have $L(x,y)=x\vee y$ for all $x\neq y\in P$, which gives a convenient notation. 
The dimension of a geometry $(P,\cL)$ is the maximal number of strict inclusions in a sequence of
nested non-empty subspaces.
The key result which allows one to construct the skew field underlying the geometry is Desargues' Theorem, which follows from the axioms in dimension $n>2$:

\medskip 

{\bf Theorem (Desargues).} \label{thdes} {\it Let $P_1P_2P_3$ and $Q_1Q_2Q_3$ be two triangles whose corresponding sides are distinct, such that the three
lines $P_j\vee Q_j$ have a non-empty intersection. Then the points $ D_j:= (P_k \vee
P_l)\cap (Q_k \vee Q_l)$ (see Figure \ref{desargues}), where $\{j,k,l\}=\{1,2,3\}$, are collinear. }

\medskip 

Let us briefly sketch the idea of the proof. We first imagine working in dimension three so that the three points $P_j$ generate a plane $\Pi=\vee P_j$ and the three points $Q_j$ another plane $\Pi'=\vee Q_j$, and we assume that we are in the generic case so that these two planes intersect in a line $L=\left ( \vee P_j\right) \cap \left(\vee Q_j\right)$. Let us show that $ D_j:= (P_k \vee
P_l)\cap (Q_k \vee Q_l)$ is non-empty and belongs to $L$. Since the lines 
$P_k\vee Q_k$ and $P_l\vee Q_l$ meet, the second axiom shows that $D_j$ is non-empty and is a single point which belongs to $P_k \vee
P_l\subset \vee P_i=\Pi$ and to $Q_k \vee Q_l\subset \vee Q_i=\Pi'$ and hence to the intersection $L=\Pi\cap \Pi'$. Thus the three points $D_j$ belong to the same line $L$. Of course we have been using crucially that the planes $\Pi$ and $\Pi'$ are distinct, and this looks bad since in fact the devil of algebra will need to use the Desargues theorem in planar geometry! But quite remarkably one can, provided the geometry is of dimension $>2$, lift the planar figure as the projection of a spatial one where the planes $\Pi$ and $\Pi'$ are distinct, and deduce the result by projection. 

\medskip

\begin{figure}[H]
\begin{center}
\includegraphics[scale=0.8]{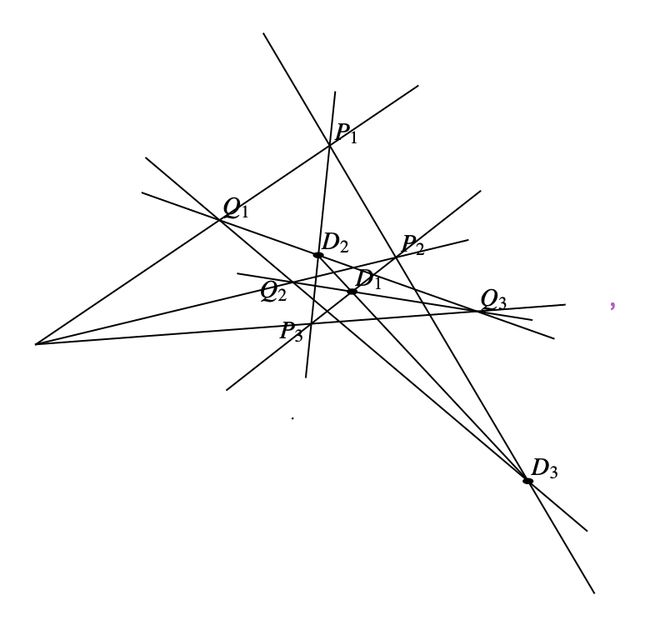}
\end{center}
\caption{Desargues' Theorem.\label{desargues} }
\end{figure}

The essential steps then, in the construction of a field $\K$  (in this section a field is not assumed to be commutative, that is, it may be a skew field) from the axioms, are the following:

\begin{enumerate}
  \item We fix a projective plane $\P$, 
 take a line $L$ of $\P$ and consider the affine space
  $\A=\P\setminus L$.
  \item We define the abelian group $T$ of translations of  $\A=\P\setminus L$.
  \item We define $\K$ as a subring of the ring of endomorphisms $\End(T)$.
\end{enumerate}
Once we   reach  the abelian group $T$ in step 2,  we are already in contact with algebra since it is a general fact that endomorphisms of an abelian group form a ring. An endomorphism $\alpha\in \End(T)$ is an additive self-map, \ie a map $\alpha:T\to T$ such that $\alpha(\tau+\tau')=\alpha(\tau)+\alpha(\tau')$ for all $\tau, \tau'\in T$ where we use the additive notation
($\tau+\tau'$ for $\tau\circ\tau'$ and $-\tau$ for $\tau^{-1}$)
for the group law in $T$.   The sum $\alpha+\beta$ of two endomorphisms is defined by
$(\alpha+\beta)(\tau)=\alpha(\tau)+\beta(\tau)$. The multiplication in  $\End(T)$ is given by the composition of maps. Very simple examples show that in general the ring $\End(T)$ is not commutative. 

\subsubsection{The group of dilations of the affine plane} Consider the affine space
  $\A=\P\setminus L$ where $\P$ is a projective geometry of dimension two inside a higher-dimensional projective geometry.
  In $\P$ two distinct lines have exactly one point in common.
  We call lines of $\A$ the intersections  $\ell\cap \A$ with the lines $\ell$ of $\P$ distinct 
 from $L$. We say that the lines $\ell_j$ of $\A$ are
  parallel, and we write $\ell_1 \parallel \ell_2$, when they coincide or do not meet in $\A$, \ie  equivalently when they coincide or their point of intersection in $\P$ belongs to the line at infinity $L$.
One checks that the first three axioms of affine plane geometry (as in E. Artin, \textit{Geometric Algebra}, 1957, Chapter II\footnote{The construction of the field $\K$ that follows, from dilations, translations and the endomorphisms of $T$ preserving axes, is also Artin's.}) are verified:
\begin{enumerate}
   \item[$\A_1$] Two distinct points determine a unique line \ie
   $$
\forall x\neq y\in \A \,, \ \exists ! \,\ell\in \cL\,, \ x\in \ell\,, \ y\in
\ell.
    $$
    \item[$\A_2$] Given a point $x$ and a line $\ell$ there exists
    a unique line $m$ such that $x\in m$ and $m\parallel \ell$.
    \item[$\A_3$] There are three non-collinear points.
\end{enumerate}

\medskip 

{\bf Definition.}\label{dilat} {\it A dilation $\sigma$ of $\A$ is a map $\sigma: \A\to \A$ such that\footnote{This includes the degenerate case where $\sigma(x)=
\sigma( y)$.}
\begin{equation}\label{subsp}
   \forall x \neq y\in \A, \ \sigma(x)\vee \sigma( y) \parallel x\vee y.
\end{equation}}

\medskip

 Let then $x_1, x_2,z_1,z_2$ be $4$ distinct points and let us look for a dilation $\sigma$ such that $\sigma(x_j)=z_j$. For such a dilation $\sigma$ and for $y\notin x_1\vee x_2$ the lines $\ell_j=x_j\vee y$ are not parallel and thus, if $\sigma(x_j)=z_j$, then $\sigma(y)$ is the unique point of intersection of the lines $m_j$ containing $z_j$ and parallel to $\ell_j$. Continuing this argument, one obtains:

\medskip 

{\bf Fact.}	
 \label{thdil} {\it A dilation $\sigma$ is completely determined
by the images $\sigma(x_j)$ of two distinct points $x_1\neq x_2$.  If
$\sigma(x_1)=\sigma(x_2)$ then $\sigma(x)$ is independent of $x$. Otherwise
$\sigma$ is bijective and its inverse is a dilation.}

\medskip 

Since parallelism is a transitive relation, the composition of two
dilations is a dilation.
It follows that the nondegenerate dilations form a group $G$ under
composition. For $\sigma\in G$ and $x\in \A$ such that $\sigma(x)\neq x$ 
the line $\ell=x\vee \sigma(x)$ is invariant under $\sigma$ because for $y\in \ell$
the parallel to $x\vee y$ passing through $\sigma(x)$ is $\ell$. Thus it is sufficient
that there exist two non-parallel lines of the form $\ell=x\vee \sigma(x)$
to ensure that $\sigma$ has a fixed point: their intersection. When $\tau \in G$
is a dilation without a fixed point we say that $\tau$ is a translation.
All the lines $\ell=x\vee \tau(x)$ are then parallel to each other. A
translation is uniquely determined by the image $\tau(x)$ of a point
$x$. It follows that the product of two translations is a translation\footnote{The identity  map is considered as a translation.}. We
denote by $T\subset G$ the subgroup of translations.
 It is by construction a
normal subgroup of $G$. The axis of a translation $\tau\neq 1$ is the common direction of the lines $x\vee\tau(x)$; by convention the identity has every axis. Moreover, we have:

\medskip 

{\bf Fact.}\label{trans} {\it The group of translations is commutative.
For $\sigma\in G$ and $\tau\in T$  the translation axis of $\sigma\tau\sigma^{-1}$ 
is the same as that of $\tau$.}

\medskip 

For two translations of different axes the commutativity follows from the figure
of the parallelogram. The general case follows. The axis of $\sigma\tau\sigma^{-1}$
is that of the lines $\sigma(x)\vee \sigma(\tau(x))\parallel
x\vee \tau(x)$  and therefore the same as that of $\tau$. For $\sigma\in G$ and $\tau\in T$ one lets $\Ad \,\sigma(\tau)=\sigma\tau\sigma^{-1}$. One checks that $\Ad \,\sigma(\tau_1\circ \tau_2)=\Ad
\,\sigma(\tau_1)\circ \Ad \,\sigma(\tau_2)$ so that $\Ad \,\sigma$ defines an automorphism of the abelian group $T$, $\Ad \,\sigma\in \Aut(T)$.
The Fact above establishes the contact with algebra: 

\medskip 

{\bf Corollary.}\label{geomalg} {\it (i) The endomorphisms $\End(T)$ of the abelian group $T$
form a ring.   \\
(ii) The map  $\sigma\in G\mapsto \Ad \,\sigma$  is a morphism of groups of
$G/T$ into $\Aut(T)$.}

\medskip 

We have already seen that for any abelian group its endomorphisms form a ring under pointwise addition and composition. For the second assertion one checks that $\Ad \,(\sigma\circ \sigma')=\Ad \,\sigma\circ \Ad \,\sigma'$.

\subsubsection{The field $\K$}
The construction of the field $\K$ then results from the following: 

\medskip 

{\bf Theorem.}\label{consfield} {\it The following equality defines a subfield of the ring 
$\End(T)$,
\begin{equation}\label{subfield}
    \K=\Ad\,G\cup \{0\}.
\end{equation}}

\medskip

To establish this result we use Desargues' Theorem in an essential way. It allows one to establish the following lemma:

\medskip 

{\bf Lemma.}\label{desimply} {\it For $x\neq y$ there exists a translation $\tau\in
T$ such that $\tau(x)=y$. 
Let $x,y,z$ be three collinear points, with $x\neq y$, $x\neq z$. There exists
 $\sigma\in G$ such that $\sigma(x)=x$ and $\sigma(y)=z$.}

\medskip 

In both cases the geometric transformation is uniquely determined and
easy to define. It remains to show that it is indeed a dilation and it is there
that Desargues' Theorem comes in. The remaining crucial lemma is then the following: 

\medskip 

{\bf Lemma.}\label{desimply1} {\it Let $\alpha\in \End(T)$, $\alpha\neq 0$,
 be such that, for any $\tau\in T$, the axis of
$\alpha(\tau)$ is the same as that of $\tau$. Let $x\in \A$. There exists
then $\sigma \in G$ such that $\alpha=\Ad(\sigma)$ and $\sigma(x)=x$.}

\medskip

Indeed, $x$ being fixed, we can parametrize the translations $\tau\in T$ by
the image $y=\tau(x)$, so that $\alpha$ determines a unique map
$\sigma: \A\to \A$ such that
\begin{equation}\label{atst}
\sigma(\tau(x))=\alpha(\tau)(x),\, \forall \tau \in T.
\end{equation}
 Let us show that $\sigma\in G$.
Let  $\tau_j\in T$ be distinct; we have $\sigma(\tau_j(x))=\alpha(\tau_j)(x)$  and
the line determined by $\sigma(\tau_j(x))$ \ie by the $\alpha(\tau_j)(x)$
is
$$
(\alpha(\tau_1)(x)\vee \alpha(\tau_2)(x))\parallel(x\vee
\alpha(\tau_1^{-1}\tau_2)(x))=(x\vee \tau_1^{-1}\tau_2(x))\parallel(\tau_1(x)\vee
\tau_2(x)).
$$
We used $\alpha(\tau_1)\in G$ and $\alpha(\tau_1)^{-1}\alpha(\tau_2)=\alpha(\tau_1^{-1}\tau_2)$ for the first parallelism, and the equality $x\vee
\tau(x)=x\vee \alpha(\tau)(x)$ for all $\tau\in T$, for the middle equality. This follows
because  the axis of $\alpha(\tau)$ is the same as that of $\tau$. Moreover $\sigma$ is not constant: otherwise $\alpha(\tau)(x)=\sigma(\tau(x))=\sigma(x)=x$ for every $\tau$, so that $\alpha=0$. We have thus shown that $\sigma\in G$.
As $\alpha\in \End(T)$ it preserves the identity map, which is the
neutral element of $T$, and so we have $\sigma(x)=x$. It remains to show that
$\alpha=\Ad(\sigma)$. Now, for $\tau\in T$,
$\Ad(\sigma)(\tau)=\sigma\tau\sigma^{-1}$ is a translation which transforms
$x$ into $\sigma(\tau(x))$ so that the equality \eqref{atst} shows that it
coincides with $\alpha(\tau)$.

\medskip 

Finally consider the set $H$ of $\alpha\in \End(T)$
 such that, for any $\tau\in T$, the axis of
$\alpha(\tau)$ is the same as that of $\tau$. By construction $H$ is
stable under  pointwise addition because the composite of two translations of the same axis is a
translation of the same axis. Then the last Lemma shows that $H=\K$. The
Theorem follows.

\subsubsection{Algebra takes over}
At this point algebra takes over in a devilish manner: starting from a field $\K$ which is not assumed to be commutative, one develops linear algebra over $\K$ by considering finite-dimensional {\em right} vector spaces (one uses the terminology {\em right module}). One then defines the projective space $\P^n(\K)$ as the quotient of $\K^{n+1}\setminus \{0\}$ by the relation 
$$
(a_j)=\xi\sim (b_j)=\eta \iff \exists k\in \K \mid a_jk=b_j, \ \ \forall j.
$$
 The elements of $\P^n(\K)$ are the points of the geometry, its lines are obtained by projecting two-dimensional subspaces and the line $L(\xi,\eta)$ with the above notations is obtained as the set of classes of the elements of the form $\xi \, a+\eta\, b$ when $(a,b)\in \K^2\setminus \{0\}$. One then easily checks the axioms $\P_1,\P_3$, while checking $\P_2$ uses the symmetry underlying a linear relation of the form
 $$
 \xi_1\,a_1+\xi_2\,a_2+\xi_3\,a_3+\xi_4\,a_4=0.
 $$
 While in the first part one could draw figures and use visual perception for the proofs including the three-dimensional proof of Desargues' Theorem, we are now in the realm of algebra and one relies on algebraic manipulations. By a result of Wedderburn, all finite fields are commutative and thus one needs  to deal with infinite fields in order to find noncommutative examples. A natural one is obtained as the twisted crossed product of the field of complex numbers by the complex conjugation, with $j^2=-1$ (see the next section) 
 $$
 \sigma\in \Aut_\R(\C), \ \ \sigma(z):= \bar z, \ \ \forall z\in \C.
 $$ 
 In other words one obtains the field of quaternions $\H$ by adjoining to $\C$ an element $j\in \H$ such that $j^2=-1$ and $j\, z=\sigma(z)\,j$, $\forall z\in \C$. To show that the obtained ring is a field, one defines, for each quaternion $q=a+b\, j$ (with $a,b\in \C$), the conjugate quaternion $\bar q:=\bar a-b\, j $ and one checks that
 $$
 q\, \bar q=\bar q\, q= \vert a\vert^2+ \vert b\vert^2,
 $$
 which shows that every non-zero element of $\H$ is invertible. One is now relying entirely on algebra since the  projective space $\P^2(\H)$ is of real dimension $8$ and hence goes beyond visual perception. The main novelty at the algebraic level is the encounter with noncommutativity. It means that one needs to exercise care with the order of terms as one does when dealing with matrices. In fact one can think of elements of $\K^{n+1}\setminus \{0\}$,  before taking the quotient, as column vectors while the right action of $\K$ is by multiplication by a $1\times 1$ matrix. This presentation shows also that one has a natural action on $\P^n(\K)$ by left multiplication of the group ${\rm GL}_{n+1}(\K)$ of invertible matrices with entries in $\K$. Linear algebra nevertheless develops in parallel with the commutative case and every vector space is free as a right module. This property in fact characterizes skew fields among noncommutative unital rings.

\section{Skew fields  and Galois}
The above describes the skew field of quaternions as obtained from the field $\R$ of real numbers using the following steps:
\begin{enumerate}
\item One considers a finite algebraic extension $\R\subset \C$.
\item The group $G$  of automorphisms of $\C$ over $\R$ admits $\R$ as its set of fixed points.
\item One effects the crossed product of $\C$ by $G$ but one twists by a $2$-cocycle.
\end{enumerate}
In the example of quaternions the group $G$ is the additive group $\Z/2\Z$ of integers modulo $2$, and the 2-cocycle appears because the adjoined element $j\in \H$ fulfills $j^2=-1$. One can try to modify the adjoined element to an element $j'$ in order to obtain the simpler formula  $j'^2=1$; the freedom one has is to take an arbitrary $u\in \C$, $u\neq 0$, and let $j':=u j$. It is then still true that $j'\, z=\sigma(z)\,j'$, $\forall z\in \C$. One has $$
j'^2=ujuj=u\sigma(u)j^2=-u\sigma(u), \    \  j'^2=1\iff u\sigma(u)=-1,
$$
and since $u\sigma(u)\geq 0$, $\forall u\in \C$, it follows that one cannot obtain a modified $j'$ of square $1$ implementing the automorphism of  $\C$ over $\R$.

\medskip 

The general construction of skew fields extends the above case of quaternions and this leads us to Galois theory, 
which governs the group of automorphisms of algebraic extensions of ordinary commutative fields.  But before entering into Galois theory one can already state the classification of skew fields when the field $\R$ of real numbers is replaced by the field $\Q_p$ of $p$-adic numbers, which we shall describe in the next Section \ref{padics}. 

\medskip 

{\bf Proposition.} {\it Let $p$ be a prime and $D$ a noncommutative central skew field over the $p$-adic field $\Q_p$, of finite dimension $n^2$ over $\Q_p$. There exists a  pair $(u,v)$ of elements of $D$ which generate $D$ as an algebra over $\Q_p$, and $k\in \{1, \ldots,n-1\}$ prime to $n$ such that 
\begin{enumerate}
\item $u$ is a root of unity of order $p^n-1$. 
\item $vu=u^pv$.
\item $v^n=p^k$.
\end{enumerate}
Moreover the value $k/n\in \Q/\Z$ is a complete invariant (called the Hasse invariant) of $D$.}

\section{Numbers as functions;  $p$-adic numbers}\label{padics}
\begin{quote}
{\it ``Nowhere in Kummer's works will you find the word `$p$-adic' (nor, for that matter, `group').
The former term and concept were introduced far later by Hensel, but Kummer used the fact
that formal power series in $p$  may define numbers modulo $p^n$  for arbitrarily high values of $n$.''}\\
---Barry Mazur\endnote{Bulletin of the American Mathematical Society,
Vol. 83, No. 5 (1977), pp. 976–988 (Review of André Weil, ed., Ernst Eduard Kummer: Collected Papers).}
\end{quote}

We are all familiar with the usefulness of approximating a smooth function by simpler functions. This can be done, for example, by examining its behavior near a given point and constructing its 
Taylor series at that point. 
 The relation between a function and its Taylor series becomes much more precise in the case of meromorphic functions. In that case the Laurent expansion of a meromorphic function around a point $z_0$ converges (uniformly on compact subsets of a   punctured disc  $ 0<|z-z_0|< r $) and looks like 
\begin{equation}
 f(z) =  \sum_{\nu=-m}^{\infty} a_{\nu}(z-z_0)^{\nu}. \label{merfunction}
\end{equation}
 Would  it  be possible to bring this  vision to the world of numbers?  Here of course we have an analogy in mind. In other words, can we  conceive a number,  be it an integer or a rational number,  as  a 
meromorphic function?

\medskip 

When studying rational functions of a complex variable, one quickly learns that their global behavior can be decomposed into local contributions around their poles. This is the content of the partial fraction decomposition: any rational function can be written as a sum of simpler terms, each of which isolates the behavior near a single pole. These local pieces are then naturally analyzed via Laurent expansions, which describe the function in a neighborhood of that point.

\medskip 

We now adopt a similar point of view for rational numbers. Instead of decomposing functions according to their poles, we decompose rational numbers according to their prime divisors. More precisely, we seek to express a rational number as a sum of terms whose denominators are powers of primes. The basic mechanism behind this decomposition is already present in Bézout’s identity: if two integers are relatively prime, one can write the inverse of their product as a sum of fractions whose denominators involve only one of the factors. Iterating this idea leads to a decomposition of a general rational number into pieces associated with individual primes.

\medskip 

This suggests a new way of thinking about rational numbers: rather than viewing them globally, we may regard them as being built from ``local components,'' each corresponding to a prime $p$. A rational number whose denominator is a power of $p$ is, in this sense, localized at the prime $p$, much as a term in a partial fraction decomposition is localized at a pole.

\medskip 

Pursuing this analogy further, one is naturally led to ask whether such a local component can be expanded in a manner analogous to a Laurent series. In other words, can we develop a power series expansion of a rational number around a prime $p$? The answer is yes, and this leads to the theory of $p$-adic numbers, where rational numbers admit expansions in powers of $p$, providing a genuinely local description of arithmetic at each prime.

\medskip 

After all,  integers  can be thought of as   functions on Spec($\Z$)\footnote{
More precisely, the ring of integers can be identified with the global sections of the structure sheaf on $\operatorname{Spec}(\mathbb{Z})$. The same principle holds for any commutative ring $A$: one has
\[
A \cong \Gamma(\operatorname{Spec}(A), \mathcal{O}_{\operatorname{Spec}(A)}).
\]}
 and we want to study their  behavior near a prime  $p \in \Spec(\Z)$. 
This was achieved by the 
 German mathematician Kurt Hensel around  1897\footnote{
Kurt Hensel, \emph{Über eine neue Begründung der Theorie der algebraischen Zahlen}, Jahresbericht der Deutschen Mathematiker-Vereinigung, vol. 6 (1897), pp. 83--88.}  by introducing {\it $p$-adic numbers},  as we explain next. Before we get to that, let us say that the history of $p$-adic numbers goes even further back to Kummer's work on {\it ideal prime divisors} and his informal use of $p$-adic methods  in his work on algebraic number theory\endnote{For a brief history of $p$-adic numbers see: 
{\it Hensel’s $p$-adic Numbers: early history}, by Fernando Gouvêa, notes for a talk at the AMS regional meeting, Providence, RI, October 2--3, 1999.}.
\medskip 

 Let us fix a prime  $p$. A $p$-adic number is a formal expression of the form 
$$ \sum_{\nu = -m}^{\infty} a_{\nu}p^{\nu},$$
where for all $\nu$, $a_{\nu} \in \{0, 1, \dots, p-1\}$. 
We denote the set of $p$-adic numbers by $\Q_p$, and by $\Z_p$, called the $p$-adic integers, the expressions of the form  
$$ \sum_{\nu \geq 0}a_{\nu} p^{\nu}.$$
Using expansions of positive integers  in base $p$, we can embed the positive integers in $\Q_p$, and then, once addition and multiplication are defined, $\Z$ and $\Q$.  We can then define addition and multiplication in $\Q_p$ by adding and multiplying in $\Z$ and ``carrying  mod $p$", but this is not convenient and rather cumbersome.   

\medskip 

 An alternative and better way is to use  
  the {\it  \(p\)-adic norm}. 
For a given prime \(p\), any non-zero rational number \(x\) can be written uniquely as:
\[
x = p^k \frac{a}{b},
\]
where \(a\) and \(b\) are coprime integers not divisible by \(p\), with \(b>0\), and \(k\) is an integer. The \(p\)-adic norm \(|x|_p\) is defined as:
\[
|x|_p = p^{-k},
\]
with \(|0|_p = 0\).  The {\it $p$-adic valuation}  is defined by $\nu_p(x) =k$ if $x\neq 0$ and $\nu_p(0) =\infty$, so that we can write  
$ |x|_p = p^{-\nu_p (x)}. $ This is of course an analogue of the order of a pole or zero of a meromorphic function like \eqref{merfunction}, defined as $\nu(f, z_0) = -m$ if $a_{-m} \neq 0$. 
The \(p\)-adic norm satisfies the non-archimedean triangle inequality:
\[
|x + y|_p \leq \max(|x|_p, |y|_p),
\]
or equivalently
$$ \nu_p(x+y) \geq \min( \nu_p(x), \nu_p(y))  \quad \quad \forall x, y.$$

As a check of their  understanding, we invite the reader to prove the  interesting {\it product formula }
\begin{equation} |x|_{\infty} \prod_p |x|_p =1,  \label{residue}
\end{equation}
where $x \neq 0$ is any rational number, $|x|_{\infty} =|x|$ is the absolute value of $x$, and the product is over the set of all primes. This formula is an analogue of the residue theorem. 
Indeed given a compact Riemann surface $X$ and a  nonzero meromorphic function $f$ on $X$, using the residue theorem we can check that 
$$ \sum  \nu(f, x) =0,$$
where the sum is over all points $x$ of $X$ and $\nu(f, x)$ is the (signed) multiplicity of the zero or pole of $f$ at $x$. We see that \eqref{residue} is the perfect (multiplicative) analogue of  this formula in the world of integers. 

\medskip 
Now the field of \(p\)-adic numbers \(\mathbb{Q}_p\) is obtained by completing the rational numbers \(\mathbb{Q}\) with respect to the \(p\)-adic norm. This process is analogous to the construction of real numbers \(\mathbb{R}\) from the rationals by completing them with respect to the usual absolute value.  So we have an infinite sequence of fields
$$ \Q_2, \, \Q_3, \, \Q_5, \, \Q_7, \dots, \Q_{\infty}= \R.$$

In this process the completion of $\mathbb{Z}$ gives the ring of $p$-adic integers and the inclusion $\Z_p \subset \Q_p$. In fact 
$$\Z_p =\{x \in \Q_p: \, \, |x|_p \leq 1\}$$ 
is a   unit ball  and is a compact subring of  $\Q_p$. Its group of units is 
$$\Z_p^* =\{x \in \Q_p: \, \, |x|_p  =1\}.$$ 
Now positive integers can be expanded in base $p$ and  are presented as finite $p$-adic integers. 
 What about negative integers? They also embed into $p$-adic integers but this time we have to use infinite sums. As another exercise,  the reader can verify the formula
$$-1 = (p-1) + (p-1)p + (p-1) p^2 + (p-1)p^3 + \cdots,$$
which is intuitively clear  in analogy with the geometric series expansion. 
\medskip 

There is yet another description of $p$-adic  numbers that is good to bear in mind.    Consider the sequence of finite rings \(\mathbb{Z}/p^n\mathbb{Z}\) with the natural projection maps   $\pi_n:\Z/p^{n+1}\Z \to \Z/p^{n}\Z$, 
$$ \Z/p\Z  \longleftarrow  \Z/p^2\Z  \longleftarrow \Z/p^3\Z  \longleftarrow \cdots.$$
The \(p\)-adic integers \(\mathbb{Z}_p\) can be defined as the {\it inverse limit}  of this system:
\[
\mathbb{Z}_p = \varprojlim \mathbb{Z}/p^n\mathbb{Z}:  = \{(x_n) \in \prod_n \Z/p^n\Z \, |\, \pi_n (x_{n+1}) =x_n, \, \, n=1,2, \ldots\}.
\]
And then we can define $\Q_p$ as the field of fractions of $\Z_p$.  This point of view is quite relevant for solving Diophantine equations.  An old idea, going back to Gauss and even earlier, is that a  necessary condition for solvability (over $\Z$) of a Diophantine equation with integer coefficients
\begin{equation}  f(x_1, \ldots, x_r)= c \label{MinHas}
\end{equation}
is that it should be  solvable over the finite rings $\Z/N\Z$  for all $N$.  And  this in turn, thanks to the Chinese remainder theorem,  is equivalent to solvability over $\Z/p^n\Z$  for all primes $p$ and all natural  numbers $n$.  Now it can be shown that solvability over $\Z/p^n\Z$ for all $p$ and $ n$ is equivalent to solvability over $\Z_p$ for all $p$.   In this regard, the Minkowski-Hasse theorem states a converse for rational solutions:   if $f$ is a quadratic form and \eqref{MinHas} is solvable over $\Q_p$ for all $p$ as well as over $\R$, then it is solvable over $\Q$. This is an example of  Helmut  Hasse's  local-global  principle.

\medskip

The \(p\)-adic metric \(d_p\) on \(\mathbb{Q}\) is defined using the \(p\)-adic norm:
\[
d_p(x, y) = |x - y|_p.
\]

This metric satisfies the {\it non-archimedean (ultrametric)}  property:
\[
d_p(x, z) \leq \max(d_p(x, y), d_p(y, z)).
\]
A theorem of Ostrowski asserts that there are only two fundamentally 
different ways to measure the ``size'' of numbers in $\mathbb{Q}$: 
the usual (archimedean) absolute value, and the $p$-adic (non-archimedean) absolute values, 
one for each prime $p$. This simply means any archimedean absolute value function on $\mathbb{Q}$ is of the form $x \to |x|^{\alpha}$ for some $\alpha >0$, and any nontrivial non-archimedean absolute value is of the form  $x \to |x|_p^{\alpha}$, for a prime $p$ and some $\alpha>0$.

\medskip

The ultrametric property is stronger than the standard triangle inequality and actually makes it very hard to visualize $\Z_p$, or any ultrametric space for that matter! For example, two balls in an ultrametric space   are either  disjoint, or one of them is contained in the other. Any open ball is both closed and open (clopen) and as a result any ultrametric space is totally disconnected and is zero dimensional.  In fact it can be shown that $\Z_p$ is homeomorphic to a Cantor set. Also,  all triangles are isosceles! In fact the two largest of the distances $d(x, y), d(x, z), d(y, z)$ are always equal.

\begin{figure}[H]
\begin{center}
\includegraphics[scale=0.6]{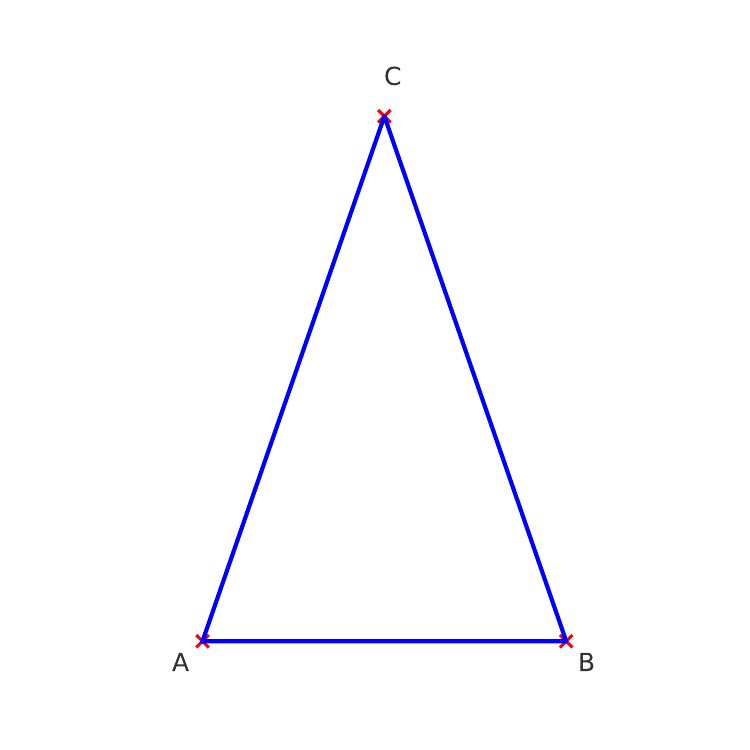}  
\end{center}
\caption{In a non-archimedean geometry all triangles are isosceles!}
\end{figure}

Our visual intuition of  metric spaces  is shaped by experiencing the Euclidean space, but, alas, we cannot isometrically embed $\Z_p$ in a Euclidean space of finite dimension: the integers $0,1,\ldots,N-1$ with their $p$-adic distances already need $N-1$ dimensions. As a result, to imagine a $p$-adic space is not easy. But luckily there is an alternative  image of a $p$-adic space that we can rely on and that is the image of  a {\it rooted  tree}. 
For example we can identify $\Z_3$  with the set of branches of the infinite ternary rooted tree depicted in the Figure  below.

\begin{figure}[H]
\begin{center}
\includegraphics[scale=0.6]{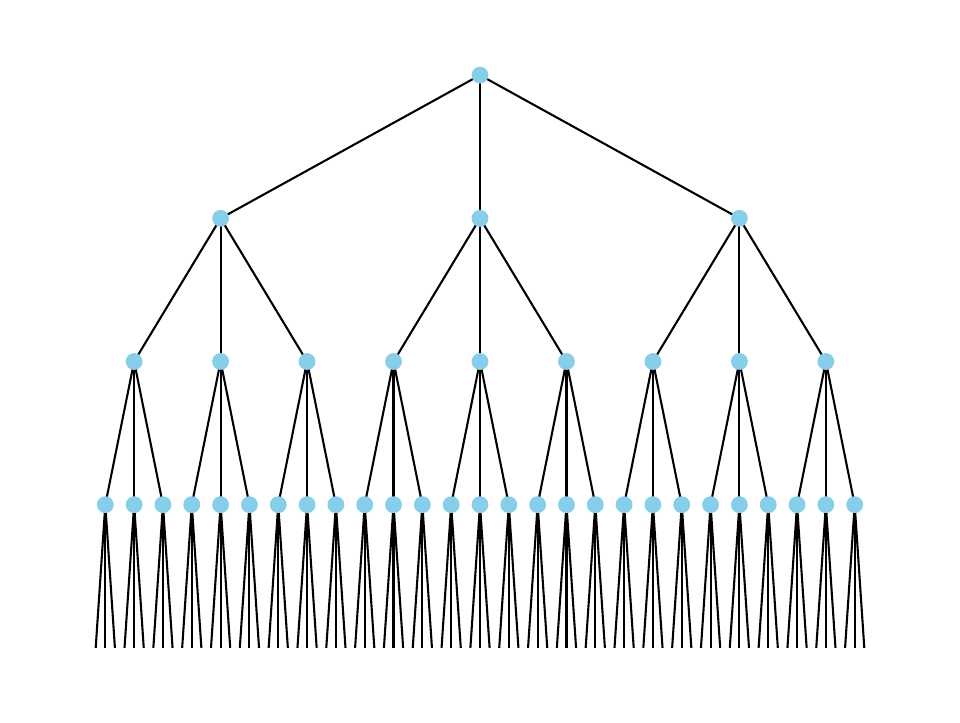}  
\end{center}
\caption{The beginning of a rooted tree for $p=3$\label{Rtree} }
\end{figure}

In general, a $p$-adic integer  is an infinite path in a rooted \(p\)-ary tree. In this realization two $p$-adic integers are close if, as paths, they remain together for many levels before diverging. Equivalently, their difference is divisible by a high power of \(p\), which in $p$-adic terms means a small $ p$-adic distance.

%Root (level 0): Represents 0 (mod \(p\)).  \\
%Level 1: Branches into \(p\) nodes, each corresponding to a digit in \(\{0, 1, 2, \dots, p-1\}\).  \\
%Level 2: From each node at level 1, branch out again into \(p\) possible next digits.  \\
%Continuing infinitely: Each node at level \(n\) corresponds to a residue class mod \(p^n\).  \\

\medskip

For deeper geometric interpretations, especially if you look at algebraic varieties over $p$-adic fields,  we can use  frameworks like rigid analytic geometry and  Berkovich geometry.\endnote{See: Matthew Baker and Robert Rumely,
Potential Theory and Dynamics on the Berkovich Projective Line,
Mathematical Surveys and Monographs, 159, American Mathematical Society, Providence, RI, 2010.}
 These provide well-defined ``analytic spaces” where one can do something analogous to complex analysis but in the non-archimedean $p$-adic setting. 
For the Berkovich line,  one  augments the usual $p$-adic line with extra 	``generic points” that capture how disks nest and interact. This ``line” has more points than just the $p$-adic numbers, and is in fact a locally compact,  (uniquely) path-connected  Hausdorff space, allowing  one to do geometry more smoothly. 
Rigid geometry  uses ``affinoids”\endnote{
In \(p\)-adic (or, more generally, non-archimedean) geometry, an \textit{affinoid} is the geometric object obtained from the spectrum (in the rigid-analytic or Berkovich sense) of a \emph{Tate algebra} or, more generally, a \emph{topologically finitely generated} algebra over a complete non-archimedean field~\(K\). Concretely:

\begin{enumerate}
    \item  Consider the algebra \(K\{T_1,\ldots,T_n\}\): the ring of power series
    \[
      \sum_{i_1,\ldots,i_n \ge 0} a_{i_1,\ldots,i_n} \, T_1^{i_1} \cdots T_n^{i_n}
    \]
    that converge on the closed unit polydisk in \(K^n\). This is an example of a \textit{Tate algebra.}

   % \item Such a Tate algebra (or a quotient thereof) is called an \emph{affinoid algebra}.

    \item The associated space \(\mathrm{Sp}(K\{T_1,\ldots,T_n\})\), defined via Berkovich or rigid-analytic constructions, is called an \emph{affinoid space}. It is the \(p\)-adic analogue of an affine variety in algebraic geometry but is equipped with the extra structure needed for analytic considerations in the non-archimedean setting. 
\end{enumerate}
In short, an \textit{affinoid} is a  ``building block'' in \(p\)-adic analytic geometry, analogous to an affine scheme in classical algebraic geometry, but adapted to the non-archimedean world through the use of suitably completed rings.}
and formal schemes to build up a geometry that can handle limits and analytic continuation in the $p$-adic realm.

\section{Division algebras over number fields}
On December 29, 1931, Kurt Hensel celebrated his 70th birthday. In honor of this occasion, a special commemorative volume of \emph{Crelle's Journal} (\emph{Journal f\"ur die reine und angewandte Mathematik}) was dedicated to him. Hensel had served for nearly 30 years as the journal's chief editor and had played a central role in promoting algebraic number theory, especially through his introduction of the $p$-adic numbers.

\medskip

Among the contributions to this Festschrift volume was a remarkable joint paper by Richard Brauer, Helmut Hasse, and Emmy Noether, entitled \emph{Beweis eines Hauptsatzes in der Theorie der Algebren}. In this seminal work, they proved that \emph{every central division algebra over a number field is cyclic}---that is, can be represented as a cyclic algebra with respect to a cyclic Galois extension of the base field. This result became known as the \emph{Brauer--Hasse--Noether Theorem}.
The significance of this theorem lies in its unifying role: it led, with Hasse's work of 1933, to a classification of central simple algebras over number fields in terms of local invariants, and showed that global algebras are determined by their completions at all places, a striking instance of a local-global principle.

\medskip

Emmy Noether's contribution to this collaboration, and more broadly to the field, cannot be overstated. She was a tireless advocate for the use of noncommutative algebraic structures---such as central simple algebras, crossed products, and representation theory---as essential tools in number theory. At a time when such methods were still viewed with some suspicion by traditional number theorists, Noether consistently emphasized the power of abstract algebra to reveal deeper structural insights.

\medskip 

Her pioneering work in the theory of ideals, group representations, and noncommutative rings laid the groundwork for what would become modern algebra. She inspired and mentored both Brauer and Hasse, and was instrumental in connecting the newly emerging algebraic language with classical arithmetic problems.

\medskip

The 1932 Brauer--Hasse--Noether paper stands as a testament not only to a beautiful mathematical result, but also to the transformative effect of Noether's algebraic vision on the landscape of 20th-century mathematics\footnote{Peter Roquette, The Brauer-Hasse-Noether theorem in historical perspective,  Springer, 2005.}.

\medskip

 When the number field is $\Q$ the Brauer--Hasse--Noether Theorem shows that in a central division algebra $D$, of dimension $n^2$, there exists a cyclic subfield $L$ of dimension $n$, contained in a field obtained by adjoining roots of unity, an automorphism $\sigma$ of $L$ of order $n$, and elements $u\in D$ and $a\in \Q^\times$ such that
$$
u^n=a, \quad x u=u x^\sigma, \  \ \forall x\in L.
$$ 
In the next chapter on Galois we shall come back to this result and its place in class field theory.

 \newpage
\theendnotes
\setcounter{endnote}{0}

\chapter{Galois}

\label{Galois}
\begin{quote}
{\it ``There was a time when Galois theory was considered a difficult and abstract topic, intended only for specialists. Moreover, I knew some excellent mathematicians of my generation who openly admitted their complete ignorance of Galois theory and, it seems, were even proud of it. Now everyone is well aware that this is one of the `core' sections that every serious mathematics student should become familiar with in the first years of study. In my opinion, the same applies to the elementary theory of algebraic number fields, up to and including  class field theory"\endnote{Preface  to the  Russian edition of Andr\'e Weil's Basic Number Theory, translated from English by L. N. Vaserstein and A. N. Parshin. Edited by I. I. Piatetski-Shapiro. Izdat. Mir, Moscow, 1972. 408 pp. }}.\\
― Andr\'{e} Weil
\end{quote}
Our goal in this  chapter  is to recount a few episodes of the short life of \'Evariste Galois and to explain along the way the concept of {\it ambiguity} which he developed. This will illustrate in particular the role of  mathematics as  a factory of concepts which then become   fundamental in the development of intellectual domains  far removed from mathematics.

\medskip 
 This should help the reader  understand that mathematics is  by no means a science confined to calculations with numbers, and  that probably the highest activity of the mathematician is to distill new fundamental ideas in a precise form. It is true that such concepts are often obtained at the price of long detours. A common feature is that the motivation is to solve a difficult question, and in this chapter on Galois theory the question is that of solving equations by radicals. The best possible outcome of such  research goes beyond the solution of the initial problem,  and indeed mathematical research leads from time to time to fundamental concepts and fundamental ideas.  Once  these  ideas  can be explained simply, they can enter the realm of philosophy and  become as important to people working in the humanities as to those working in the sciences.

 \medskip 
Besides his theory of ambiguity,  Galois introduced in his work a vast generalization of complex numbers now called {\it Galois imaginaries},  and constructed in this manner many examples of finite fields. This discovery was published during Galois's short life and the new finite fields bear Galois's name in the Anglo-Saxon countries where they are denoted as $GF(q)$, where $q=p^n$ is a prime power,  while the French language creates a macabre image by evoking Galois's body since in French the words for field and body are the same.
  
  \medskip  
  Galois's life was short:   he was born on October 25, 1811, and died tragically on May 31, 1832.  He was only 17 years old when he found the main ideas of his theory as witnessed in the few papers which were published while he was alive.  The letter which he wrote in the night preceding the fatal duel is a shining testimony of the perfect vision he had of the immense mathematical territory he had uncovered,  and of the contrast between the clarity of his writing---read with the help of our modern algebra language---and the  succession of misunderstandings occurring during his lifetime! 

\medskip 
The foundations of  modern algebra and Galois theory can be traced back to the profound contributions of Italian mathematicians in the 16th century.  The tendency to attribute new ideas or theories to a single person is nearly universal.  For instance,  it is more convenient to speak of Einstein's theory of special relativity than to  call it the Einstein-Poincar\'e-Lorentz-Fitzgerald-Michelson-Morley  special theory of relativity.  While this  simplification is somewhat inevitable and useful, as it facilitates communication for example,  it is crucial to recognize the collaborative nature of many breakthroughs. Galois theory is not exempt from this pattern and we shall thus  spend some time with several key predecessors: Lagrange,  Gauss and Abel.

\section{Preparing the ground: Lagrange}\label{GalLagrange}

As J.~Pierpont pointed out in 1895\endnote{ James Pierpont, Lagrange's place in the theory of substitutions. Bull. Amer. Math. Soc. 1 (1895), no. 8, 196-204.}, in his study of Lagrange's great memoir {\it Réflexions sur la résolution algébrique des équations},
\begin{quote}{\it ``The few examples I have chosen from Lagrange himself and from his immediate disciples will show, I think, how incomparably superior his methods were to those of his predecessors, Hudde, Saunderson, Le S\oe ur, and Waring; and it would be no difficult or ungrateful task to show how easily the ideas of Galois spring from the same source that inspired Ruffini, Cauchy, and Abel."}
\end{quote}
and more specifically a few pages earlier: 
\begin{quote} {\it ``By means of this new calcul Lagrange was placed in a position to tell in advance the result and character of certain investigations, in much the same way that algebra serves for numerical problems. Lagrange himself characterizes his method in the following words:
`These, then, if I mistake not, are the true principles for the resolution of equations. The analysis is reduced, as is seen, to a species of calculus of combinations by means of which one finds à priori the results one should expect.' Lagrange gives the new calculus a broad and solid basis. Among the various theorems he established for rational functions of the roots of a general equation of $n$th degree, one is of fundamental importance: a function $V$ which takes on $n!$  values for the substitutions of the symmetric group is root of an irreducible equation of degree $n!$ whose coefficients are rationally known. The roots of this equation are rational functions of one another, and possess the remarkable property that every rational function of the roots of the given equation can be expressed rationally in one of them, and hence the roots themselves. Similar functions he defines as those having the same group. Two similar functions are rationally expressible by each other. A rational function of the roots which takes on $\rho$ values for the symmetric group, is root of an equation of degree $\rho$, whose coefficients are rational in the coefficients of the given equation. Further, $\rho$ is a divisor of $n!$."}
\end{quote}
As we shall emphasize later,  this idea of Lagrange allows one to  ``master an equation," but his goal was to understand the solvability of `general equations,' while Abel and Galois also applied his reduction to `specific equations'. This is an important distinction. 
Let us now quote from Lagrange's paper: 

\begin{quotation}
\noindent {\it ``In this memoir, I intend to examine the various methods and attempts that have been made in this part of Algebra. Until now, these attempts have only served to find new methods for equations of the third and fourth degrees, none of which seem to be generally applicable to equations of a higher degree. The goal is to analyze the algebraic resolution of these equations found so far, to reduce them to general principles, and to demonstrate why these methods succeed for the third and fourth degrees but fall short for higher degrees.

``This examination will have a dual advantage. On one hand, it will shed more light on the known resolutions of the third and fourth degrees. On the other hand, it will be useful for those who wish to engage in the resolution of higher degrees by providing them with different perspectives on this matter and, especially, saving them from a large number of useless  steps and attempts."}\\
― Lagrange\footnote{From the introduction to {\it R\'{e}flexions sur la r\'{e}solution alg\'{e}brique des \'{e}quations}, 1770.}
\end{quotation}

\begin{figure}[H]
\begin{center}
\includegraphics[scale=0.9]{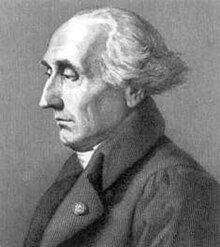}
\end{center}
\caption{Joseph-Louis Lagrange (1736-1813).\label{Lagrange} }
\end{figure}

In this section, we aim to elucidate the contributions of one of Galois's predecessors, Lagrange, and explain  how Lagrange's work influenced Galois. Lagrange himself, in his paper to be discussed soon, makes numerous references to work of earlier mathematicians such as B\'ezout, Euler, and even pioneers like Cardano and Tartaglia, underscoring their contributions to  advancements in the theory of equations. Among these, we shall briefly examine Euler’s  1733 attempt to solve the general quintic. 
\medskip

Euler's most important contribution in this paper was not a solution, which as we know is impossible, but a general method for solving the quadratic, cubic and  quartic  equations that provided the key insight for all future work.
This method  was the first to propose, for equations of every degree, a systematic reduction of the solution of one polynomial to that of a simpler one of lower degree, known as a {\it resolvent.}
This idea was the direct inspiration for Joseph-Louis Lagrange, whose work analyzing Euler's method ultimately led to the proof that the quintic  cannot  be solved by radicals.
In fact, prior to Euler, the solution for the quartic was a complicated, messy procedure. Euler's genius was to find a more elegant and structured approach.
He assumed the four roots of a (reduced) quartic equation 
$$x^4 + px^2 + qx + r = 0$$
 could be written in a very specific form:
\begin{align*}
x_1 &= \sqrt{y_1} + \sqrt{y_2} + \sqrt{y_3} \\
x_2 &= \sqrt{y_1} - \sqrt{y_2} - \sqrt{y_3} \\
x_3 &= -\sqrt{y_1} + \sqrt{y_2} - \sqrt{y_3} \\
x_4 &= -\sqrt{y_1} - \sqrt{y_2} + \sqrt{y_3}
\end{align*}

 Euler showed that by substituting these into the quartic, the three unknown values $y_1$, $y_2$, and $y_3$ were the roots of a \textit{new} cubic (degree 3) polynomial, which is now called the {\it Euler resolvent}. Euler was hoping that the same method could be applied to a fifth-degree equation to show that it is solvable in radicals. He ends his paper, {\it A conjecture on the forms of the roots of equations}, 
 with the following words:\endnote{Presented to the St.\ Petersburg Academy on November 2, 1733.
Originally published in Latin as
\textit{De formis radicum aequationum cuiusque ordinis coniectatio},
Commentarii academiae scientiarum Petropolitanae 6 (1738), 216-31.
The quotation is adapted from the translation from the Latin by Jordan Bell, arXiv:0806.1927.}

\begin{quote}
{\it ``So perhaps by a similar use for the fifth power an artifice could be found
such that the equation
\[
x^{5} = a x^{3} + b x^{2} + c x + d
\]
could finally be resolved. $\dots$ However, I leave the completion of this 
problem to others who delight in these occupations, or to myself at another
time, and I am content to have perhaps shown a suitable and natural approach."}
\end{quote}

 Euler's  work was picked up decades later by  Lagrange.
Lagrange wasn't just happy that the method \textit{worked} in degrees 2, 3 and 4; he wanted to know \textit{why}. He analyzed the solutions for the cubic and quartic and realized they shared the same deep structure, as we shall next see.

\medskip 

In his memoir of 1770 (printed in 1772),  Joseph-Louis Lagrange (1736, Turin, Italy-1813, Paris, France),   recently appointed  in Berlin as the director of mathematics at the  Prussian  Academy  of Sciences,  undertook a monumental study of the theory of algebraic equations, the {\it R\'{e}flexions sur la r\'{e}solution alg\'{e}brique des \'{e}quations}.  His ambitious goal  in this  220-page  paper was to analyze  all the work on algebraic equations that was done before him, in particular to understand why those strange formulas for solutions of  cubic and quartic equations work,  to see if they can be extended to higher-degree equations, and to open the way for further development of the theory based on new principles.  He introduced the general notion of {\it resolvent} and of {\it resolvent equation}, a resolvent being a rational function of the roots, and understood the importance of the action of permutations on the roots and on the rational functions of the roots and their invariance properties for the solvability by radicals. This paved the way for Ruffini, Abel, Cauchy, and Galois above all, to think about solvability of equations in a modern way, based on ideas of group theory and group actions. 
 It should be mentioned that simultaneously with Lagrange, Vandermonde had submitted a paper  advancing similar ideas. But his paper  took three years to be published and  hence went  unnoticed for some time.

\medskip

To start with,  let us say that there would be no Galois theory without  complex numbers and the fact that they form an algebraically closed field. As we saw earlier, for the creators of complex numbers like  Bombelli who thought  deeply about them, it was not clear at all that a complex number can have even, say,  a cube root. A more general question was to understand the nature of roots of unity and their existence. It took some 200 years to reach a satisfactory solution to this question when the formula, now attributed to Abraham de Moivre, was eventually   proved  by Euler in 1748 when he showed   that for each positive integer $n$ there are $n$ distinct $n$-th roots of unity among complex numbers\endnote{For the  fascinating  history of this discovery see: Galois' Theory of Algebraic Equations by J. P.  
Tignol. }.   This he proved by observing that 
$$(\cos \theta + i \sin \theta)^n =  \cos n \theta + i \sin n \theta.$$
From  this  one obtains  all the $n$-th  roots of unity  as $\xi_k = \cos \frac{2 \pi k}{n} + i \sin \frac{2 \pi k}{n},  \, k=1, 2, \dots, n.$

\medskip

Note that $\sin$ and $\cos$ are not algebraic functions and belong to the realm of analysis. A much deeper fact, proved by Gauss some fifty years later in his celebrated book {\it Disquisitiones Arithmeticae,} is that the equation $x^n-1=0$ is in fact solvable over rational numbers by radicals of order strictly less than $n$. Article 360 of the last section  of Gauss's book proves it for a prime exponent, from which it follows for every $n$.  

\medskip 

Beyond  the existence of  roots of unity, there is another miracle that happens with complex numbers.  As is  well known, the imaginary 
unit $i$ solves  the equation $x^2+1=0$.  Now in fact it  turned out that   any polynomial, with real or complex  coefficients, can be solved over  complex numbers. This amazing fact, called the {\it fundamental theorem of algebra}, was essentially proved first, incompletely,  by  d'Alembert  in 1746,  and then by Gauss with a different method in his doctoral  dissertation  of 1799.\endnote{Gauss gave 4 different proofs of the 
fundamental theorem of algebra in his career. The first proof (1799) is incomplete: it leaves a topological gap, only filled by Alexander Ostrowski in 1920. D'Alembert's proof rests mainly on an expansion of algebraic functions in fractional powers, which he did not prove and which was only established later, by Puiseux; a lesser gap is that one had to assume the existence of the  minimum  of a continuous function on a closed disk in the plane. His argument gives  a minimum principle (called d'Alembert's lemma), proved by elementary means only later, by Argand (1806), for non-constant polynomial functions: if $p(z_0) \neq 0$, then in any neighborhood of $z_0$ there is a point $z_1$ such that $ | p(z_1)|< | p(z_0) |$,  which implies the fundamental theorem of algebra, since $|p(z)|\to\infty$ as $|z|\to\infty$ puts the minimum of $|p|$ inside a large disk. } Why do we call the fundamental theorem of algebra a miracle?
 Because we added only the roots of  one polynomial $x^2+1$  to the real numbers, out  of  infinitely many possible polynomials. Yet that was enough to solve all polynomial equations!  This property is certainly not shared by most other field extensions.  For example, to   get to the algebraic closure of the finite field $\mathbb{F}_p,$  we have to add solutions of  equations $x^{p^n}-x=0$ for all $n$. As a result,  its algebraic closure $\overline{\mathbb{F}}_p$ is an infinite extension of $\mathbb{F}_p,$ while the algebraic closure of $\mathbb{R}$ is an extension of degree two.

\medskip 
The preamble to the work of Lagrange,  and all of Galois theory in fact,  is formed of two fundamental results in the theory of symmetric functions which we first recall in general before turning to cubic equations. 
 Both results are easy to prove. The Girard-Vi\`ete formulas and Newton's identities were known by the time of Newton in the 17th century, while the general theorem on symmetric polynomials was proved around 1770 by Waring, Vandermonde and Lagrange.  Let us recall them now. 
Let
\[
P(x) = x^n + a_1 x^{n-1} + \cdots + a_{n-1}x + a_n
\]
be a monic polynomial with roots $r_1, \dots, r_n$ in some extension field. Then
\[
P(x) = \prod_{i=1}^n (x - r_i).
\]

Expanding the product and comparing coefficients yields the Girard-Vi\`ete formulas, which relate the coefficients of $P$ to the elementary symmetric polynomials in the roots:
\[
a_1 = -(r_1 + \cdots + r_n),
\]
\[
a_2 = \sum_{i<j} r_i r_j,
\]
\[
a_3 = -\sum_{i<j<k} r_i r_j r_k,
\]
\[
\cdots
\]
\[
a_n = (-1)^n r_1 r_2 \cdots r_n.
\]

Equivalently, if $e_k$ denotes the $k$-th elementary symmetric polynomial
\[
e_k(r_1,\dots,r_n) = \sum_{1 \le i_1 < \cdots < i_k \le n} r_{i_1}\cdots r_{i_k},
\]
then
\[
a_k = (-1)^k e_k(r_1,\dots,r_n).
\]

A polynomial $f(x_1,\dots,x_n)$ is called symmetric if it is invariant under all permutations of the variables.

\medskip 

{\bf Theorem.} {\it Every symmetric polynomial $f(x_1,\dots,x_n)$ with coefficients in a commutative ring $R$ can be expressed uniquely as a polynomial in the elementary symmetric polynomials
\[
e_1, e_2, \dots, e_n.
\]
That is,
\[
f(x_1,\dots,x_n) = F(e_1,\dots,e_n)
\]
for a unique polynomial $F$.}

\medskip 
This theorem shows that the elementary symmetric polynomials generate the entire ring of symmetric polynomials:
\[
R[x_1,\dots,x_n]^{S_n} = R[e_1,\dots,e_n].
\] This  fact is repeatedly used in the work of Lagrange and his followers. 

\medskip 

Now,   one of the key insights of Lagrange in his {\it R\'eflexions}   was to introduce the so-called {\it Lagrange resolvent} and the {\it resolvent equation} as the concepts behind the formulas for solving equations of degrees 2, 3, and 4. Let $j$ be a primitive cube root of unity. The Lagrange resolvent of a cubic with roots $a, b, c$  is the expression 
$$ t  =  a + j b  +  j^2c.$$
Under  permutation of roots, we obtain 6 expressions $t_1, \dots, t_6$ and the resolvent equation 
$$ (X-t_1)(X-t_2) \dots (X-t_6)=0.$$
But we also see that the third power of $t$ is invariant under cyclic permutations. 
Lagrange noticed two things about this equation: first, that its  coefficients  are symmetric polynomials in the roots and hence can be expressed in terms of $A, B, C,$ the coefficients of the cubic; and second,    that it is an  equation in $X^3.$  It thus follows that its roots are expressible by radicals in rational functions of $A, B, C$.   Finally he notes that the roots of the original cubic $a, b, c$ can be expressed in terms 
of $t_1, \dots, t_6$, after a suitable ordering.  For example 
$$ a= \frac{1}{3}(a+b +c + t_1 + t_4).$$
This of course shows that the cubic is solvable by  radicals,  and in fact leads to Cardano's formula. Lagrange showed that a similar idea works for quartic equations where now the resolvent equation is of degree 24, but still is solvable by radicals. When he tried equations of degree 5 using his resolvent, he obtained an equation of degree $5!=120$ but he could not show that it is solvable by radicals. In fact, for the general quintic, it is not. 

\medskip 

  In general, for an equation of degree $n$ with roots $x_1, x_2, \dots, x_n$, let us define its Lagrange resolvent by 
$$ t= x_1 +   j x_2 + \dots + j^{n-1} x_n,$$
where $j$ is a primitive $n$-th root of unity. By permuting the roots one obtains $n!$ expressions $t_i, i=1, \dots,  n!.$ They are roots of the resolvent equation $\prod (X-t_i) =0,$  the coefficients of which are polynomials in the coefficients of the original equation. Moreover the original solutions $x_i$   can be written in terms of the $t_i$, the roots of unity and the coefficients of the equation. It follows that if the resolvent equation is  solvable by radicals, then the original equation will also be solvable by radicals.  

\medskip 

Now Lagrange went much further and formulated a general notion of resolvent for an equation in his {\it R\'eflexions}. It should be a  rational function $t$ 
of the roots such that any root can be expressed rationally in terms  of $t$.  He proved  a remarkable result about  these resolvents which we quote here from his original paper in French and then explain:

\begin{figure}[H]
\begin{center}
\includegraphics[scale=0.4]{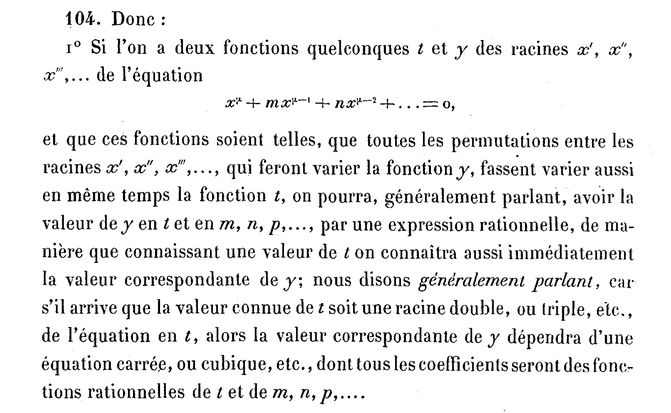}
\end{center}
\caption{Article 104 from Lagrange's {\it  R\'eflexions} paper  where his main theorem appears. }
\end{figure}

And here is a translation of article 104 of Lagrange: 

\begin{quote}
\noindent {\it  \textbf{104. Therefore:}

\medskip

1$^\circ$ If we have two arbitrary functions \( t \) and \( y \) of the roots 
\( x', x'', x''', \ldots \) of the equation
\[
x^i + m x^{i-1} + n x^{i-2} + \ldots = 0,
\]
and if these functions are such that any permutation of the roots 
\( x', x'', x''', \ldots \), which changes the function \( y \), also changes at the same 
time the function \( t \), then, generally speaking, one can express the value of 
\( y \) in terms of \( t \) and in terms of \( m, n, p, \ldots \) by a rational expression, 
in such a way that, knowing one value of \( t \), one immediately knows the corresponding 
value of \( y \). We say \emph{generally speaking}, because if it happens that the 
known value of \( t \) is a double root, or a triple root, etc., of the equation in 
\( t \), then the corresponding value of \( y \) will depend on a quadratic, or cubic, 
etc., equation whose coefficients are all rational functions of \( t \) and of 
\( m, n, p, \ldots \).}
\end{quote}

In formulating his theorem, Lagrange uses the phrase \emph{``generally speaking.''} 
This indicates that his theorem holds for numerical roots as long as the values of $t$ are distinct, as in the generic case. 
What does this mean precisely? It means that the roots
\[
x', x'', x''', \ldots
\]
are to be regarded as \emph{algebraically independent}. Equivalently, one works over the field of rational functions in the variables $x', x'', x''', \ldots.$
A modern formulation of Lagrange's theorem adopts exactly this point of view, as we explain next.

\medskip

Let $K$ be a field of characteristic $0$ and $t \in K(x_1, \ldots, x_n)$ a rational function in variables 
$x_1,\ldots,x_n$ over $K$. 
Let us define   the stabilizer of $t$ as the group
\[
G_t = \{ \sigma \in S_n \mid t(x_{\sigma(1)}, \ldots, x_{\sigma(n)}) 
= t(x_1,\ldots,x_n) \},
\]
where $S_n$ is  the permutation group of $n$ objects. 
For example, if $t$ is a symmetric function, then $G_t = S_n$, 
while  if $t = \sum a_i x_i$, where the coefficients  $a_1, \ldots, a_n$ are distinct, 
then $G_t$  reduces to the trivial group.  Now the theorem of Lagrange  can be formulated as follows:\endnote{For a modern proof of this fundamental theorem of Lagrange and some of its consequences see:   Prasolov, V. V. {\it Polynomials. } Translated by Dimitry Leites. Springer, 2004.}

\medskip 

{\bf Theorem (Lagrange).} {\it
Let $t , y  \in K(x_1,\ldots,x_n)$ and $G_t \subset G_y$. 
Then $y = R(t)$, where $R$ is a rational function whose coefficients are symmetric 
functions in $x_1,\ldots,x_n$.}

%\medskip 

%Let $t$ be a rational function in the roots $x_1, \dots, x_n$ of a polynomial and let $y$ be another rational function in the roots. The question is : when  can %we  assert that $y$ is expressible as a rational function in $t$ and the coefficients of the polynomial?  
%Clearly a necessary condition for this to hold is that if $y$ changes under a permutation of $x_i $ then  $t$ must also change. The surprising  result of %Lagrange is that, {\it generally speaking}, the converse is also true. That is if $y$ changes under a permutation of the roots then so does $t$, then  $y$ must %be a rational function of $t$.  We can take $y=x_i,$ any root. It follows that if $t$ is such that  it takes $n!$ distinct values under permutations  and the %equation has simple roots then each root can be expressed rationally in terms of the resolvent $t$. In  the  formulation of his theorem Lagrange says {\it %generally speaking}. This means that his  theorem, whose essence is elimination theory, is correct for polynomials with  general, not numerical, coefficients, %that is with coefficients from the field of rational functions as we explain next. 

\medskip

 This  theorem  of Lagrange   certainly makes it  clear  that  he had   grasped  some important elements   of Galois theory in the `generic case' in the sense that we  explained above.  As we shall see later, one  novelty brought in by Galois theory was  to  define  the Galois group  of  equations  with {\it numerical coefficients,} and prove  the Galois correspondence.

\medskip 

How did all this work of Lagrange provide a foundation for Galois theory some 60 years
later?
 Not to mention its impact on Ruffini's and Abel's work.  Let $K\subset L$ be a  field extension. An  element $\alpha \in L$ is a {\it primitive element} for this extension if $L= K(\alpha).$  That is, every element of the larger field $L$ is a rational function in $\alpha$ with coefficients in the base field $K.$ Let now $L$ be the splitting field of a polynomial $f(X) \in K[X]$ with distinct roots, $K$ of characteristic $0$, and let $x_1, \dots, x_n$ denote its roots. Right at the beginning of his  first memoir of 1831,  Galois  claims (without full  proof) that there are integers  $n_i$ such that the expression $t= \sum n_i x_i$, now called a {\it Galois resolvent},   takes $n!$ distinct values under permutation of roots. Now Lagrange's theorem  implies  that $t$ is a primitive element for this splitting field. As we shall see in later sections, this primitive element (the Galois resolvent) and the associated equation then played a central role in Galois’s theory.

\medskip

The importance of the permutation group and its subgroups, and its action on roots, was implicitly understood by Lagrange without having a proper terminology and 
notation for them.  The German school of modern algebra, starting  with Dedekind, already in his  G\"ottingen lectures in the 1850s, started to reformulate Galois theory as a theory of field extensions and derive its main theorems in a more invariant  way. The final outcome, Artin's Galois theory, published in 1942,  establishes  Galois theory  without  any reference to the primitive element theorem or Galois resolvents. This is not surprising from a mathematician who despised coordinates!\endnote{In his book Geometric Algebra on  page 13 after proving the isomorphism between the endomorphism ring of a finite-dimensional vector space and the ring of matrices,  Artin says: ``Mathematical education is still suffering from the enthusiasm
which the discovery of this isomorphism has aroused. The result has been that geometry was eliminated and replaced by computations. 
\dots\ It is my experience that proofs involving matrices can be shortened by $50\%$  if one throws the matrices out. Sometimes it can not be done; a determinant may have to  be computed."}
In any case,  this was certainly a step in the right direction as it opened the way for further development of Galois theory in the hands of Grothendieck and his school of algebraic geometry as we shall touch on in a later section. 
 Incidentally, in Artin's approach    the primitive element theorem  can be proved  using  the fundamental theorem of Galois theory.

\medskip 

  To end this section on Lagrange's work,  let us give a concrete example\footnote{See: Connes, Alain; Dixmier, Jacques.  Sur les équations du 3-ème et du 4-ème degré: de Galois et Lagrange au miracle de Morley. (French)  Enseign. Math. 70 (2024), no. 1-2, 283-306.} of a non-linear  resolvent for quartic equations with some remarkable properties. At the end of Lagrange's article, in his discussion of B\'ezout's 1762 article, we find the following rational expression of the four roots $(a, b, c, d)$. This expression yields only three different values when the roots are permuted
\begin{equation} \label{equgam}
\varphi(a,b,c,d)=\frac{a b-c d}{a+b-c-d}
\end{equation}

  \begin{figure}[H]	\begin{center}
\includegraphics[scale=0.65]{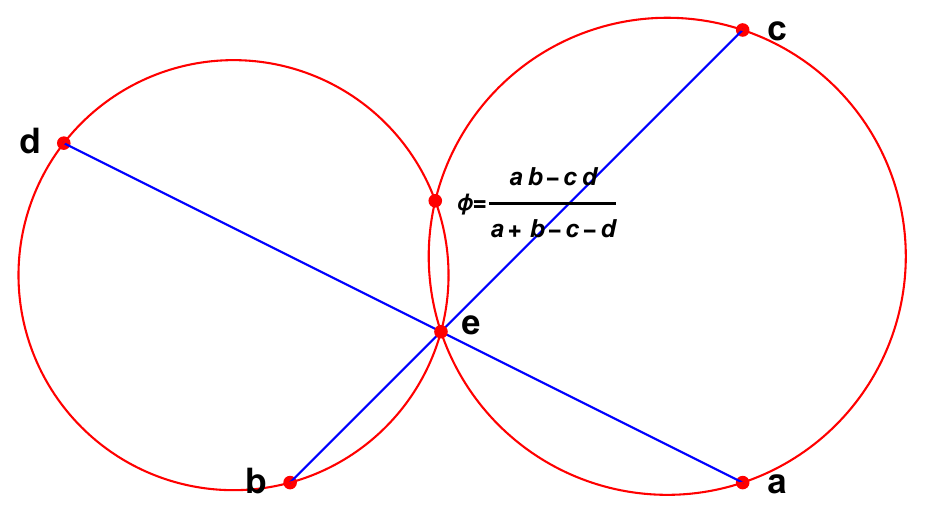}
\end{center}
\caption{The two circles $(a, c, e)$ and $(b, d, e)$ intersect at $\varphi$. \label{circles}}
\end{figure}

 \begin{figure}[H]	\begin{center}
\includegraphics[scale=0.6]{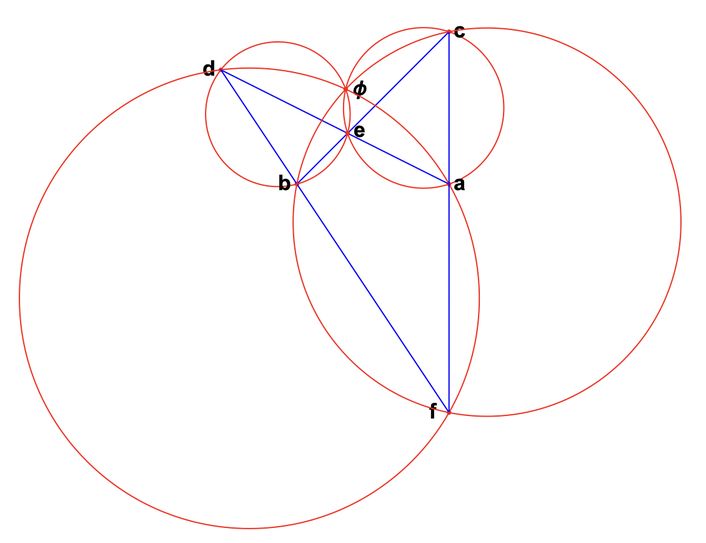}
\end{center}
\caption{The point $\varphi$ is the intersection of the circles $(a, c, e)$, $(b, d, e)$, $(a, d, f)$, $(b, c, f)$. \label{4circles}}
\end{figure}

This expression is rationally equivalent to the classical expression $\psi(a, b, c, d) = ab + cd$, and one verifies through a direct calculation the following special case of Lagrange's general theorem mentioned above:  denoting by $s_j$  the elementary symmetric functions of the roots, one has the equalities:
\begin{equation} \label{equgam1}
\varphi = \frac{s_1 \psi - 2 s_3}{4 \psi + s_1^2 - 4 s_2}, \quad \psi = \frac{(s_1^2 - 4 s_2)\varphi + 2 s_3}{s_1 - 4 \varphi}
\end{equation}
The expression \eqref{equgam} is covariant under the action of the affine group, \ie for $g(z) = \lambda z + \mu$, $\lambda \neq 0$:
\begin{equation} \label{equgam2}
\varphi(g(a), g(b), g(c), g(d)) = g(\varphi(a, b, c, d))
\end{equation}

This covariance indicates that the point $\varphi(a, b, c, d)$ should be interpreted geometrically in the complex plane.
We provide a geometric interpretation of $\varphi(a, b, c, d)$.

\medskip 

{\bf Proposition.}
{\it Let $a, b, c, d \in \mathbb{C}$ be in general position, with $a+b\neq c+d$. The point $\varphi(a, b, c, d) \in \mathbb{C}$ is the point of intersection of the four circles circumscribed around the triangles $(a, c, e)$, $(b, d, e)$, $(a, d, f)$, $(b, c, f)$, where $e$ is the intersection of the lines $(ad)$ and $(bc)$, and $f$ is the intersection of the lines $(ac)$ and $(bd)$.}

\medskip 

It suffices to demonstrate that the point $\varphi$ is the second point of intersection of the circles circumscribed around the triangles $(a, c, e)$, $(b, d, e)$. We use the covariance for the affine group, which allows us to assume that $e=0$. An inversion with center $e$ (or rather the mapping $z\mapsto 1/z$, an inversion followed by a reflection, which also takes circles through $0$ to lines) then reduces the equality to a simple calculation.

\section{Vi\`ete and the division of the circle}
Long before Gauss’s work on cyclotomy, Fran\c{c}ois Vi\`ete showed how the geometry of circle division could reveal the structure of a seemingly intractable polynomial equation.
In 1593, the Flemish mathematician Adriaan van Roomen, also known
as Adrianus Romanus, issued a challenge to mathematicians throughout
the world in his \emph{Ideae mathematicae}: solve the following
equation, written here in modern notation.
\begin{align}
&x^{45}-45x^{43}+945x^{41}-12300x^{39}
\notag\\
&\quad{}+111150x^{37}-740259x^{35}+3764565x^{33}
\notag\\
&\quad{}-14945040x^{31}+46955700x^{29}-117679100x^{27}
\notag\\
&\quad{}+236030652x^{25}-378658800x^{23}+483841800x^{21}
\notag\\
&\quad{}-488494125x^{19}+384942375x^{17}-232676280x^{15}
\notag\\
&\quad{}+105306075x^{13}-34512075x^{11}+7811375x^9
\notag\\
&\quad{}-1138500x^7+95634x^5-3795x^3+45x
\notag\\
&=\sqrt{\frac74-\frac{\sqrt5}{4}
             -\sqrt{\frac{15-3\sqrt5}{8}}}.
\label{eq:van-roomen}
\end{align}

Fran\c{c}ois Vi\`ete recognized the trigonometric structure hidden
in this formidable expression. If \(P(x)\) denotes the polynomial
on the left, then
\[
P(2\sin\theta)=2\sin(45\theta),
\]
while the right-hand side is \(2\sin(\pi/15)\). The equation therefore
reduces to \(\sin(45\theta)=\sin(\pi/15)\). In modern notation, its
forty-five distinct real roots are
\[
x_j=2\sin\left(\frac{\pi}{675}+\frac{2\pi j}{45}\right),
\qquad j=0,1,\ldots,44.
\]
Vi\`ete published his response in 1595, giving all twenty-three
positive solutions. The remaining twenty-two roots are negative
and are included in the modern formula above.

\medskip 

This episode can be regarded as an early step toward the algebraic
theory of \emph{cyclotomy}, or circle division. Solving the equation
amounts to dividing a known angle into forty-five equal parts.
Its smallest positive root, \(2\sin(\pi/675)\), is the side length
of a regular \(675\)-gon inscribed in the unit circle. The connection
with roots of unity is explicit: the angles \(\theta_j\) in the
solution formula give complex numbers \(z_j=e^{i\theta_j}\)
satisfying \(z_j^{1350}=1\), and \(x_j=(z_j-z_j^{-1})/i\).
Although circle division had been studied since antiquity,
Vi\`ete's solution exhibited an algebraic connection between
polynomial equations, regular polygons, and roots of unity that
anticipates later cyclotomic theory as we discuss next.

\section{Gauss and the regular heptadecagon}

\begin{quote}
{\it ``The principles upon which the division of the circle depend, and geometrical divisibility of the same into seventeen parts, etc."}\\
― Gauss\footnote{Gauss's Mathematical Diary, first entry, March 30, 1796.}
\end{quote}

One of the highlights of Euclid's {\it Elements} is  Proposition 11 in book IV, in which he    shows that the regular pentagon is constructible with ruler and compass. Euclid's proof is rather  hard to follow as it  solely relies on geometric arguments  without any use of algebra.  Proofs of constructibility of equilateral triangles and squares are much easier and appear in earlier sections of the {\it Elements}. With these  results  known, one knew  that regular polygons with $3, 4, 5, 6, 8, 10, 12, 15, 16$  sides are all constructible by ruler and compass. And no constructible polygon was known, beyond those obtained from 3, 4, 5 and 15 sides by repeated doubling, until 
 Gauss entered the scene.

\medskip

In 1796,  the  18-year-old Carl Friedrich Gauss  showed  that the regular 17-gon, the {\it heptadecagon},    can be constructed with ruler and compass. This was the first major breakthrough in the subject in   more than 2000 years since the work of Euclid.  Gauss, then a first-year student at
 G\"{o}ttingen University, announced his discovery with much excitement  in a short post in  the   magazine {\it Intelligenzblatt der Allgemeinen Literatur-Zeitung} of Jena, No. 66, June 1, 1796, with the heading {\it Neue Entdeckungen} (New Discoveries).  Let us read this  announcement
by Gauss:  

\begin{quote}
{\it ``It is well known to every beginner in geometry that various regular polygons, namely the triangle, square, pentagon, fifteen-gon, and those which can be geometrically constructed by repeatedly doubling the number of sides of one of them, exist. This was already known in Euclid's time, and it seems that since then one has generally agreed that the domain of elementary geometry does not extend further: at least, I know of no successful attempt to expand its boundaries on this side. Therefore, it seems to me that the discovery deserves more attention, namely that besides those regular polygons, a multitude of others, such as the seventeen-gon, is capable of a geometric construction. This discovery is actually only a corollary of a theory of greater scope that is not yet fully developed, and as soon as this theory is completed, it is to be presented to the public."}  \,  (C. F. Gauss, 1796)
\end{quote}

This result, very dear to Gauss,   convinced him  to pursue mathematics as opposed to his original intention of studying philology.  Later on,  in one of the last pages of  his book {\it Disquisitiones Arithmeticae}, Gauss gave an explicit formula for $\cos \frac{2 \pi}{17}$ in terms of square roots\endnote{In the French edition of the Disquisitiones, translated by Poullet-Delisle, published by A. Blanchard in 1979, there is a typo in the formula which introduces a minus sign in front of the coefficient 2 of the huge radical. This change gives $\cos(\frac{8 \pi}{17})$ instead of $\cos \frac{2 \pi}{17} $.}. This manifestly shows that the regular 17-gon is constructible by ruler and compass:
 \begin{equation} \label{gauss17}16 \cos \frac{2 \pi}{17} = -1 + \sqrt{17}  + \sqrt{34 - 2\sqrt{17}} 
+ 2 \sqrt{17 + 3 \sqrt{17} - \sqrt{34 - 2\sqrt{17} } - 2 \sqrt{34 + 2\sqrt{17}}}
\end{equation}
 It is said that Gauss  even wished a regular 17-gon be engraved on  his gravestone, though this wish was not  carried out since the end result would almost look like a circle.

 \medskip 

Soon after this discovery,  Gauss went much further  and showed  in his  book  {\it Disquisitiones Arithmeticae},  first published in Latin in 1801,  that  a sufficient condition for the regular $n$-gon  to be constructible with ruler
and compass is that $n$  be of the form
$$ n = 2^k p_1p_2  \cdots p_l$$
where $p_i $  are  distinct {\it Fermat primes},  that is,  primes of the form $p = 2^{2^m} + 1$. Gauss also correctly claimed, without giving a proof, that this  condition is necessary as well. Gauss's method  of proof can now be understood as a special case of Galois theory for cyclotomic polynomials where the Galois group is abelian, and in fact cyclic when $n$ is prime, as for the 17-gon.    In the very last line  of {\it Disquisitiones Arithmeticae}, Gauss gives a list of all constructible regular $n$-gons for $n$ below $300:$ 
\begin{eqnarray*} 2, 3, 4, 5, 6, 8, 10, 12, 15, 16, 17, 20, 24, 30, 32, 34, 40, 48, 51, 60, 64,  68,  & &\\
 80, 85, 96, 102, 120, 128, 136, 160, 170, 192, 204, 240, 255, 256, 257, 272. & & \end{eqnarray*}

\begin{figure}[H]
\begin{center}
\includegraphics[scale=1.2]{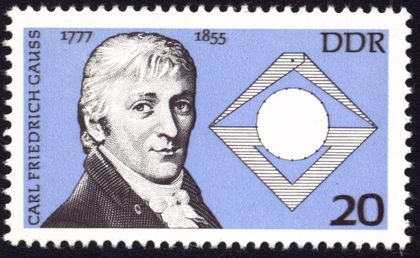}
\end{center}
\caption{The 17-division of the circle next to Gauss's portrait
(Deutsche Post, former East Germany).}
\end{figure}

In a letter to his former student Christian Gerling,  dated January 6, 1819, Gauss recalls his youthful discovery of laws of cyclotomy:

 \begin{quotation} 
\noindent {\it ``The history of this discovery has up to the present nowhere been publicly
 alluded to by me; I can give it very exactly, however. The day was the March
 29, 1796, and chance had absolutely nothing to do with it. Before this, indeed
 during the winter of 1796 (my first semester in G\"ottingen), I had already discovered everything related to the separation of the roots of the equation
 $$ \frac{x^p-1}{x-1} =0$$
 into two groups, on which the beautiful theorem on the lower part of page 637
 depends, without making note of the day. After intensive consideration of the
 relation of all the roots to one another on arithmetical grounds, I succeeded
 during a holiday in Braunschweig, on the morning of the day alluded to (before
 I had got out of bed), in viewing this relation in the clearest way, so that I could
 immediately make special application to the 17-side and to the numerical verification. Of course still other investigations of the seventh section of the D.A.
 were added later.  I announced this discovery in the Literaturzeitung of Jena
 where my advertisement was published in May or June 1796.''}

\end{quotation} 

The  {\it Disquisitiones Arithmeticae} of Gauss is  a model of mathematical writing.  He  discovered the group of automorphisms of the cyclotomic extension associated to a prime $p$.\endnote{For any natural number $n$, the $n$-th cyclotomic extension is the field obtained by adjoining the roots of the equation $x^n-1=0$ to $\Q$.}  He writes (in Latin):
\begin{figure}[H]
\begin{center}
\includegraphics[scale=0.6]{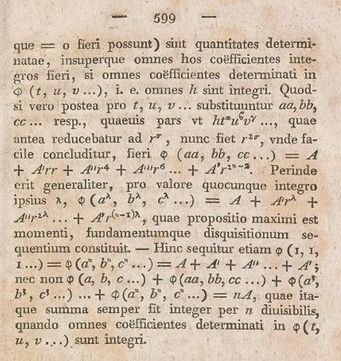}
\end{center}
\caption{Disquisitiones\label{disq1} }
\end{figure}
 Gauss states that if, in a rational expression
 $\phi(t,u,v,\dots)$, one takes for $t,u,v,\dots$   roots of the equation 
$x^p=1$  (where $p$ is prime), then one can put the result in the canonical form of a polynomial  in terms
of a primitive root $r$.  Then the key proposition is that if one raises all the arguments of $\phi$ to the same 
power, the result is the same as raising $r$ to this power in the canonical expression. This means that 
raising $r$ to a power (prime to $p$) defines an automorphism of the cyclotomic extension.  The key phrase {\bf  ``quae propositio maximi est momenti,  fundamentumque disquisitionum sequentium constituit"}\footnote{English translation: ``This proposition is of the greatest importance and forms the foundation of the subsequent investigations."}
shows that he was fully aware of the importance of this discovery. 

\begin{figure}[H]
\begin{center}
\includegraphics[scale=1]{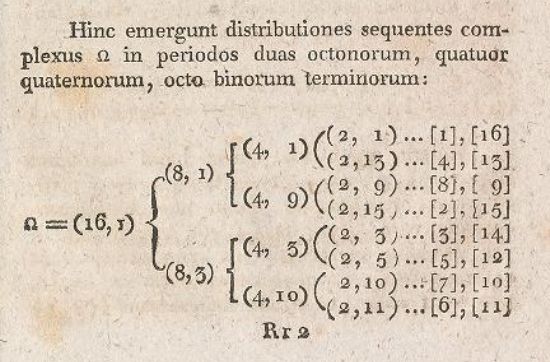}
\end{center}
\caption{Disquisitiones\label{disq2} }
\end{figure}

To construct the regular polygon with seventeen sides one starts from the equation $x^{17}=1$ and more precisely from the irreducible factor $\sum_0^{16}x^j$. The roots are permuted by the maps $x\mapsto x^n$, \ie under the multiplicative group $\F_{17}^*$ which is a cyclic group $G$ of order $16$,  and Gauss chooses the number $3$ as a generator,  whose powers give the following list of elements of $G$.
$$
\{1,3,9,10,13,5,15,11,16,14,8,7,4,12,2,6\}
$$
 The first step is to consider the unique subgroup of $G$ of index $2$ and the sums for $ \xi:=\exp(2\pi i/17)$
 $$
(8,1):=\xi ^{16}+\xi ^{15}+\xi ^{13}+\xi ^9+\xi ^8+\xi ^4+\xi ^2+\xi, \   (8,3):= \xi ^{14}+\xi ^{12}+\xi ^{11}+\xi ^{10}+\xi ^7+\xi ^6+\xi ^5+\xi ^3.  
 $$
 By construction $(8,1)+(8,3)=-1$ and one finds that the $8\times 8=64$ terms which appear in the product give $(8,1)(8,3)=-4$,  so that $(8,1)$ and $(8,3)$ are the  solutions of the  second-degree  equation $x^2+x-4=0$ whose roots are $-\frac 12\pm \frac 12 \sqrt{17}$.  One finds $(8,1)=-\frac 12+ \frac 12 \sqrt{17}$.  The next step is to find the equation whose roots are the sums 
 $$
(4,1)= \xi ^{16}+\xi ^{13}+\xi ^4+\xi, \  \ (4,9)=\xi ^{15}+\xi ^9+\xi ^8+\xi ^2
 $$
 By construction one has $(4,1)+(4,9)=(8,1)$ and one finds that the $4\times 4$ terms which appear in the product give $(4,1)(4,9)=-1$;  thus $(4,1)$ and $(4,9)$ are solutions of the second-degree  equation $x^2-(8,1)x-1=0$.  The next step determines the equation fulfilled by $(2,1)=\xi ^{16}+\xi$ as $x^2-(4,1)x+(4,3)=0$, where $(4,3)=\xi^{14}+\xi^{12}+\xi^5+\xi^3$.  Thus one obtains the algebraic relation \eqref{gauss17}.  

\medskip 

\begin{figure}[H]
\begin{center}
\includegraphics[scale=0.4]{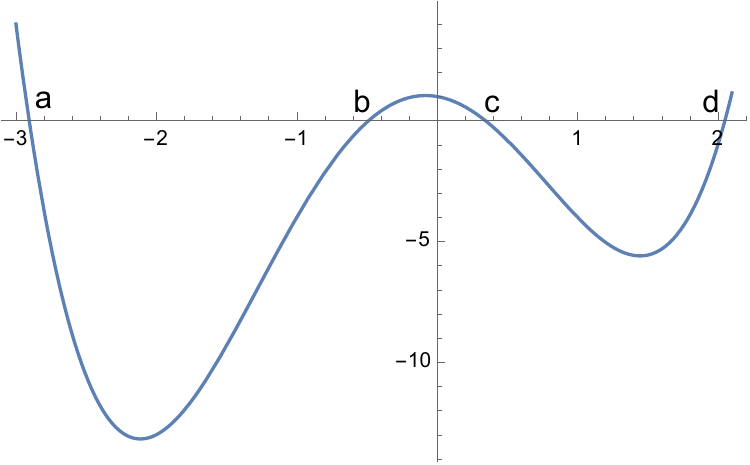}
\end{center}
\caption{The 4 roots of $x^4+x^3-6 x^2-x+1=0$,  $a=(4,10)$,  $b=(4,9)$,  $c=(4,3)$,  $d=(4,1)$.\label{graph} }
\end{figure}

\begin{figure}[H]
\begin{center}
\includegraphics[scale=0.4]{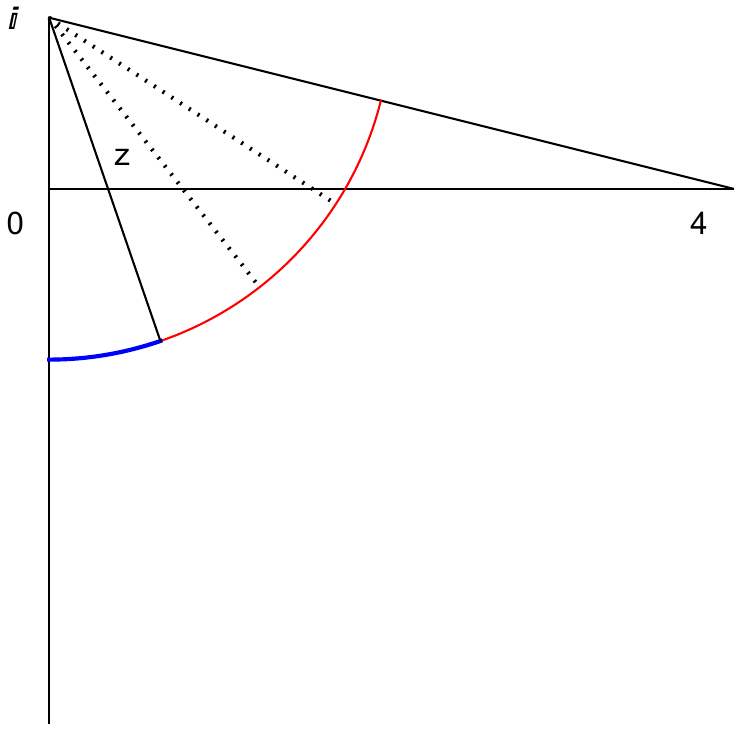}
\end{center}
\caption{Construction of $c=z$.\label{firststep} }
\end{figure}

\begin{figure}[H]
\begin{center}
\includegraphics[scale=0.5]{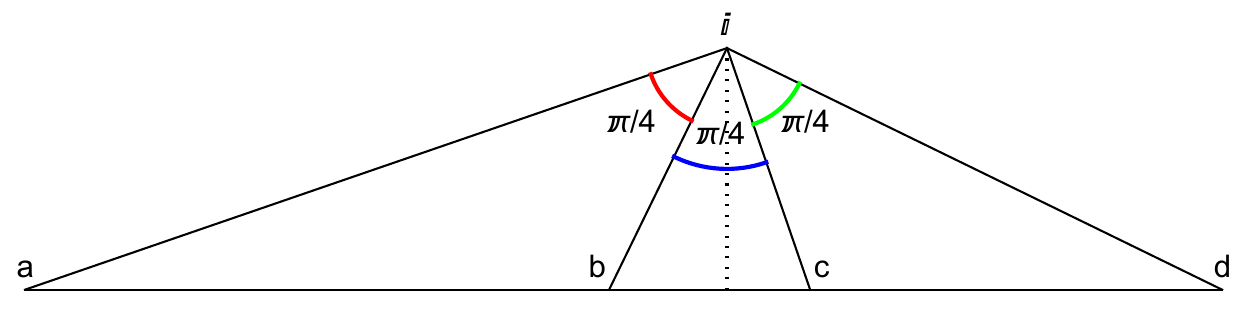}
\end{center}
\caption{The angles of the lines $(i,x)$.\label{compass} }
\end{figure}

\begin{figure}[H]
\begin{center}
\includegraphics[scale=0.5]{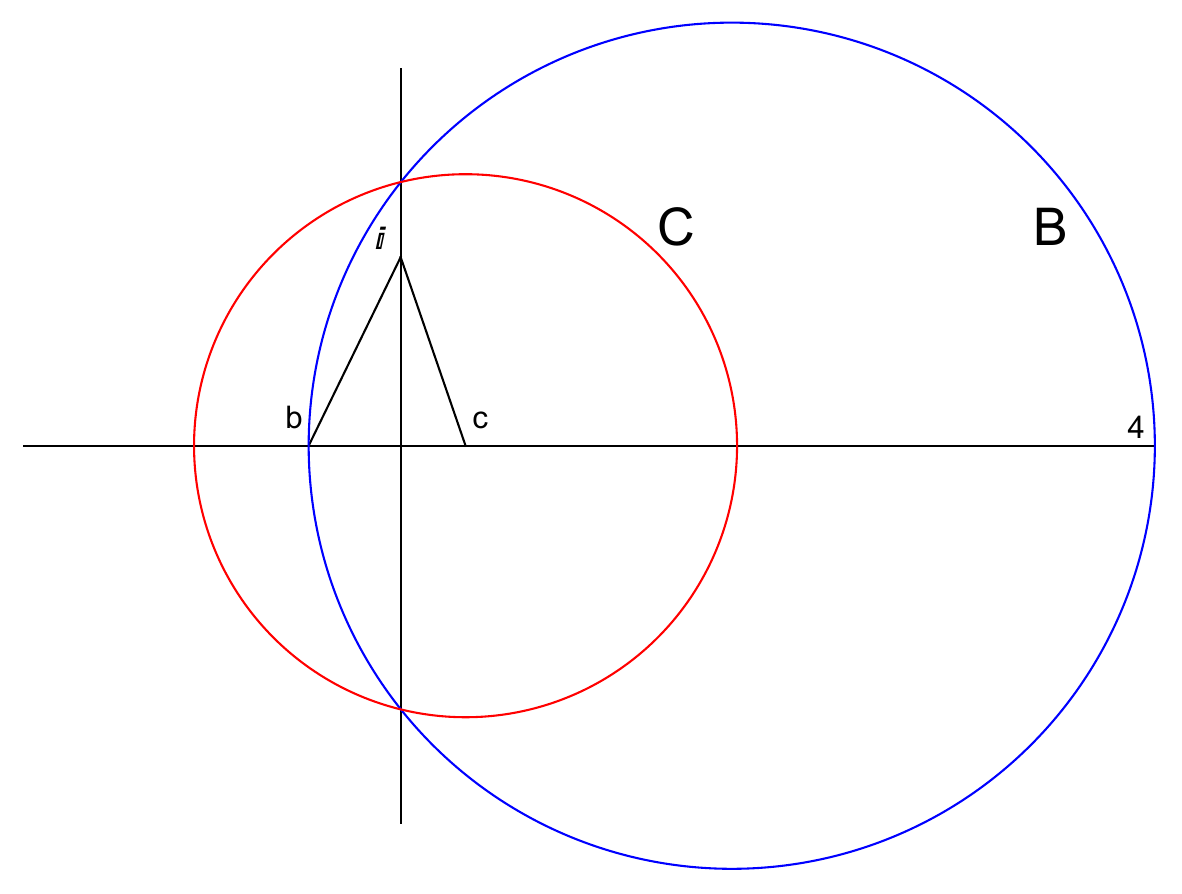}
\end{center}
\caption{The circle $C$ (in red) has center $c$ and contains the intersection of the imaginary axis with the circle with diameter $(b,4)$.\label{last} }
\end{figure}

\begin{figure}[H]
\begin{center}
\includegraphics[scale=0.8]{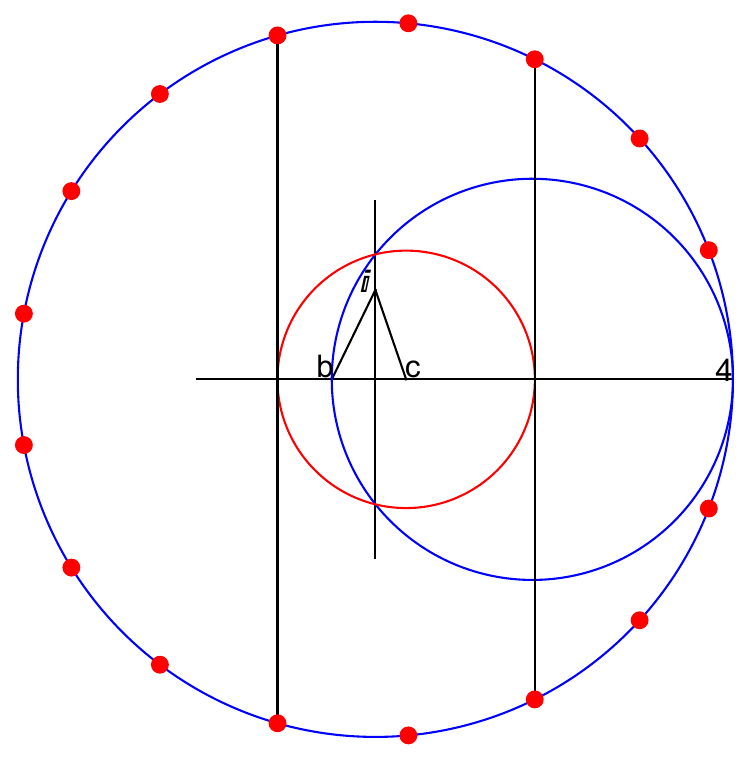}
\end{center}
\caption{The numbers $4 \exp(2\pi i n/17)$.\label{root17} }
\end{figure}

 The 4 real numbers $(4,1),(4,9),(4,3)$ and $(4,10)=\xi^{11}+\xi^{10}+\xi^7+\xi^6$  are the roots of the  equation $P(x)=0$ where $P(x)=x^4+x^3-6 x^2-x+1$.  The graph of $P$ is shown in Figure \ref{graph}.
To  construct geometrically these $4$ roots one first constructs $c$ as follows.  One  divides the angle $(0,i,4)$ into  four equal parts and intersects with the real line 
 as shown in Figure \ref{firststep}.
 Thus the angle $(0,i,z)$ is $\frac 14 (0,i,4)$.  The reason why $z$ of Figure \ref{firststep} fulfills $P(z)=0$ is that one has
\begin{equation}\label{onefourth}
	\frac{(z-i)^4}{i(4-i)}=\frac{1}{17} \left(1+16 z -6 z ^2-16 z ^3+z ^4\right)-\frac{4i}{17}  \left(1-z -6 z ^2+z ^3+z ^4\right)
\end{equation}
 so that, for real $z$, this ratio is real exactly when $P(z)=0$.  
 Moreover, using \eqref{onefourth}, one sees that by construction the lines joining $i$ to the $4$ roots have relative angles which are multiples of $\frac \pi 4$ as  shown in Figure \ref{compass}. Thus one can construct the $4$ points $a,b,c,d$ with ruler and compass. The final step in the construction  is to consider the circle $C$ of center $c$ which passes through the points where the circle $B$ with diameter $(b,4)$ meets the imaginary axis, as shown in Figure \ref{last}. The intersection of $C$ with the real axis is then formed of the two points $4 \cos(\frac{6 \pi}{17})$ and $4 \cos(\frac{10 \pi}{17})$. Intersecting the verticals through these points with the circle of center $0$ and radius $4$, one constructs the vertices of the regular polygon with $17$ sides as  shown in Figure \ref{root17}. 

  \section{Abel in Paris} 

\begin{quotation}
\noindent {\it  ``It
 is a common truth, today, that the general equation of degree greater  than 4
 cannot be solved by radicals... this truth has become common (by hearsay)
 despite the fact that most geometers are unaware of the proofs of Abel and Ruffini."}\\
 ― \'Evariste Galois
\end{quotation}

\medskip 

The Norwegian  mathematician Niels Henrik Abel was born on August 5,  1802,  and died on  April 6, 1829.   Basically it's Galois who takes over  in perfect continuity with the work of Abel. We tried to find out with Christian Skau, who is a specialist in Abel's work,  if there was any chance that Galois could have met with Abel in Paris. We had always imagined that they could have sat together in a Parisian caf\'e and discussed mathematics! But the conclusion is that  it was absolutely impossible that Abel met Galois. Galois was too young when Abel came to  Paris in 1826. 
  
  \begin{figure}[H]
\begin{center}
\includegraphics[scale=0.7]{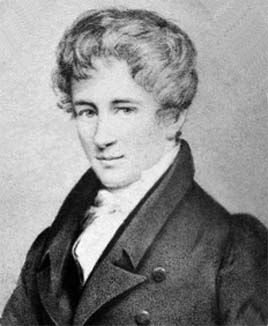}
\end{center}
\caption{Niels Henrik Abel\label{abel} }
\end{figure}

  Here is the answer of Christian Skau to the inquiry about a possible meeting of Galois with Abel:
  \begin{quote}
 {\it ``I'll try to answer the questions you ask about Abel and his stay in Paris. Unfortunately Abel did not meet Galois, and he was not  aware of any of Galois's articles before he died in 1829. We know from Abel's personality that he would have been overjoyed to have met Galois, or just have been aware of Galois's early papers. He would immediately have recognized
the genius of Galois and he would have lavished praise upon him and promoted the young Galois in any way he could without the slightest envy.

Abel lived at the address Ste. Marguerite no.41, Faubourg St. Germain, close to St. Germain-des-Pres. He lived as a pensioner, paying 120 Francs per month, with Monsieur and Madame Cotte. There is a street in Paris named after Abel, Rue Abel in 12-e Arrt, with the subscript: (1802-1829, Math\' ematicien Norvegien).
Abel lived a virtuous life while in Paris. In a letter to his mentor Holmboe in Oslo he writes: `...Occasionally I visit Palais Royal, which the French call ``un lieu de perdition". There one sees ``des femmes de bonne volont\' e" in considerable numbers, and they are not at all intrusive. The only thing one hears is: ``Voulez vous monter avec moi? Mon petit ami, petit m\' echant". Being an engaged man I never listen to them and leave Palais Royal  ``sans la moindre tentation", although many of them are very beautiful........'

One interesting bit of information about Abel's stay in Paris: At the end of his life Liouville told Mittag-Leffler (the founder of Acta Mathematica) that he considered it one of his life's greatest regrets that he, as a 17-year-old student at \'Ecole Polytechnique during the autumn of 1826, did not befriend and make acquaintance with Abel. Liouville had seen Abel several times at \'Ecole Polytechnique (presumably Abel tried to contact Cauchy (who was teaching there)--with little success, by the way), but he (Liouville) was too bashful to approach Abel.''	}

  \end{quote}

By the end of the 18th century, an almost 300-year   search for a formula to solve quintic equations, similar  to those found for cubics and quartics, appeared to reach a conclusion with a negative result. Paolo Ruffini (1765-1822), influenced significantly by Lagrange's work, asserted that a general quintic equation is not solvable by radicals. Despite Ruffini's essentially correct proof, he received limited recognition due to his complicated writing style, lack of good notations,  and the length of his proof. His result was first published in book form in 1799 with limited impact. Cauchy, however, recognized the importance of his work:
\begin{quotation}
\noindent {\it ``Your memoir on the general solution of equations is a work which I have always believed should be kept in mind by mathematicians and which, in my opinion, proves conclusively the algebraic unsolvability of general equations of higher than fourth degree."}\\
 ---Cauchy to Ruffini, 1821. 
\end{quotation}

Abel's work on the theory of equations resulted in two major theorems. His first theorem, published in complete form in Crelle's Journal in 1826,  was the first complete proof of  the unsolvability by radicals of the general quintic equation. His second result is a special case of Galois's theorem: Abel showed that  if the Galois group of the equation is an abelian group then the equation is solvable by radicals. In his own words: 
\begin{quote}
{\it ``En général je suis parvenu à démontrer le théorème suivant: `Si les racines d'une équation d'un degré quelconque sont liées entre-elles de sorte, que toutes ces racines peuvent être exprimées rationnellement au moyen 
de l'une d'elles, que nous désignerons par $x$; si de plus, en désignant par $\theta x$, $\theta_1 x$ deux autres quelconques des racines en question, on a
$$
\theta \theta_1 x=\theta_1 \theta x
$$
l'équation dont il s'agit sera toujours résoluble algébriquement.'\,''}\endnote{English translation: 
``In general, I have succeeded in proving the following theorem: `If the roots of an equation of any degree are related to each other in such a way that all these roots can be expressed rationally by means of one of them, which we will denote by $x$; furthermore, if by denoting by $\theta x$, $\theta_1 x$ any two other roots in question, we have
$$
\theta \theta_1 x = \theta_1 \theta x,
$$
then the equation in question will always be solvable algebraically.'\,''}
\end{quote}
This result was also published in Crelle's Journal in 1829, nine days before his death.  It  can also be understood as  a  generalization of  Gauss's theorem on solvability by radicals of cyclotomic polynomials. Abel's primary source in these works is the work of Lagrange which we sketched in the first section of this chapter and  also the work of Cauchy on the theory of permutation groups.

\medskip

 In the last  chapter   of {\it Disquisitiones Arithmeticae},  Gauss states that  the principles underlying his theory of cyclotomic polynomials and the division of the circle
work not only for  circular functions (sine, cosine, etc.) but also for a much larger class of transcendental
 functions, for example those that depend on the lemniscate  integral 
$$ \int \frac{dt}{\sqrt{1-t^4}}.$$ 
This comment of Gauss became the  springboard for another major work
of Abel on the division of the lemniscate and eventually his theory of elliptic  and more generally abelian functions.  In particular  he showed that the lemniscate  can be divided by ruler and compass into $n $  equal arcs for 
all the values of $n$ for which the circle can be divided.

 \section{Cauchy}
When he was in Paris, Abel had tried to meet Augustin-Louis Cauchy (1789-1857), one of the greatest mathematicians of the 19th century. In a letter to his mentor Holmboe, 
Abel writes, on the  24th of October 1826:
\begin{quotation}
\noindent {\it ``M. Cauchy est celui des mathématiciens qui sait le mieux comment les mathématiques pour le moment doivent être traitées. Il y a des choses excellentes, mais sa manière manque de clarté. Je ne le compris presque point d'abord, mais à présent je suis en train. Il fait publier une suite de mémoires sous titre exercices de mathématiques. Je les achète et je les lis assidument. Il en vient de paraitre 9 livraisons à partir du commencement de cette année. Mr. Cauchy est presque le seul qui s'occupe des mathématiques pures. Mrs. Poisson, Fourier, Ampère etc. etc. s'occupent presque exclusivement du magnétisme et d'autres objets physiques."}\endnote{English translation: ``Mr. Cauchy is the mathematician who knows best how mathematics should currently be treated. There are excellent things, but his manner lacks clarity. I hardly understood him at first, but now I am getting there. He has been publishing a series of papers under the title `Mathematical Exercises.' I buy them and read them diligently. There have been 9 issues released since the beginning of this year. Mr. Cauchy is almost the only one who deals with pure mathematics. Messrs. Poisson, Fourier, Ampère, etc., are almost exclusively involved with magnetism and other physical subjects."}
\end{quotation}

\begin{figure}[H]
\begin{center}
\includegraphics[scale=1.3]{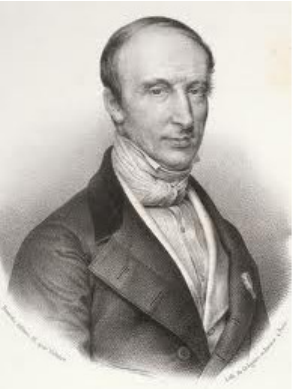}
\end{center}
\caption{Cauchy.\label{cauchy} }
\end{figure}

The French historian Ren\'{e}  Taton  has investigated the interactions between Cauchy and Galois and revealed that already 
  when Galois  was still only  17 years old, Augustin Cauchy had  presented two memoirs of Galois to the French Academy of Sciences on  May 25 and June 1, 1829.  The second was entitled ``Recherches sur les \'{e}quations alg\'{e}briques du degr\'{e} premier''.  In July 1829 Galois's father committed suicide after being the victim of a campaign of slander against him.  Moreover it was the second time that Galois had failed at the entrance exam of the \'Ecole Polytechnique, which at the time was at the top of the French grandes \'ecoles system.
    Galois was infuriated by the lack of understanding of  the mathematics examiner, who, as the story goes, did not understand Galois's explanations of the  logarithmic  function. But fortunately Galois was accepted at the \'{E}cole Normale Sup\'{e}rieure (ENS),  which he entered in 1829. The next episode centers around a letter of Cauchy to the Academy of Sciences of Paris. 

\medskip 

{\it Mr. President,

 I proposed to present today to the Academy:
 
  1)  the report on the work of the young Galois,
  
2) a memoir  on the analytical determination of primitive roots, in which  I show how this determination can be reduced to the solution of numerical equations whose roots are all  positive integers.
 Held up at home by an indisposition, I regret not being able to attend
 today's meeting, and I would ask you to put 
my name on the agenda of the next meeting for the two subjects I have just mentioned.

Please accept the assurances of the highest consideration with which
I have the honor to be,
Mr. President, 
your most humble and most obedient servant.

A.-L. Cauchy, 
Member of the Academy}

  \begin{figure}[H]
  \centering
  \begin{minipage}{0.45\textwidth}
    \centering
    \includegraphics[scale=0.4]{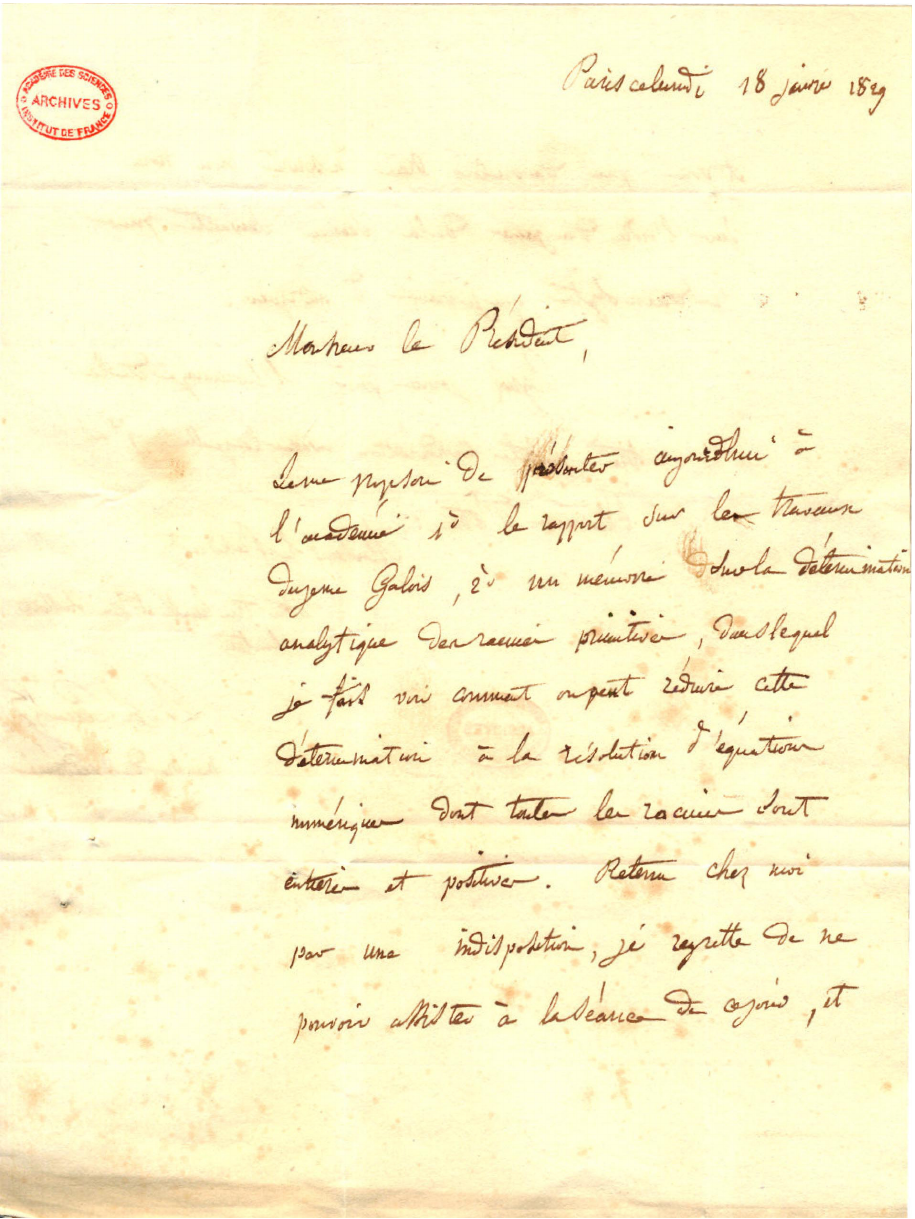}
    \caption{Letter of   Cauchy to the Paris Academy of Sciences.}
  \end{minipage}
  \hfill
  \begin{minipage}{0.45\textwidth}
    \centering
    \includegraphics[scale=0.4]{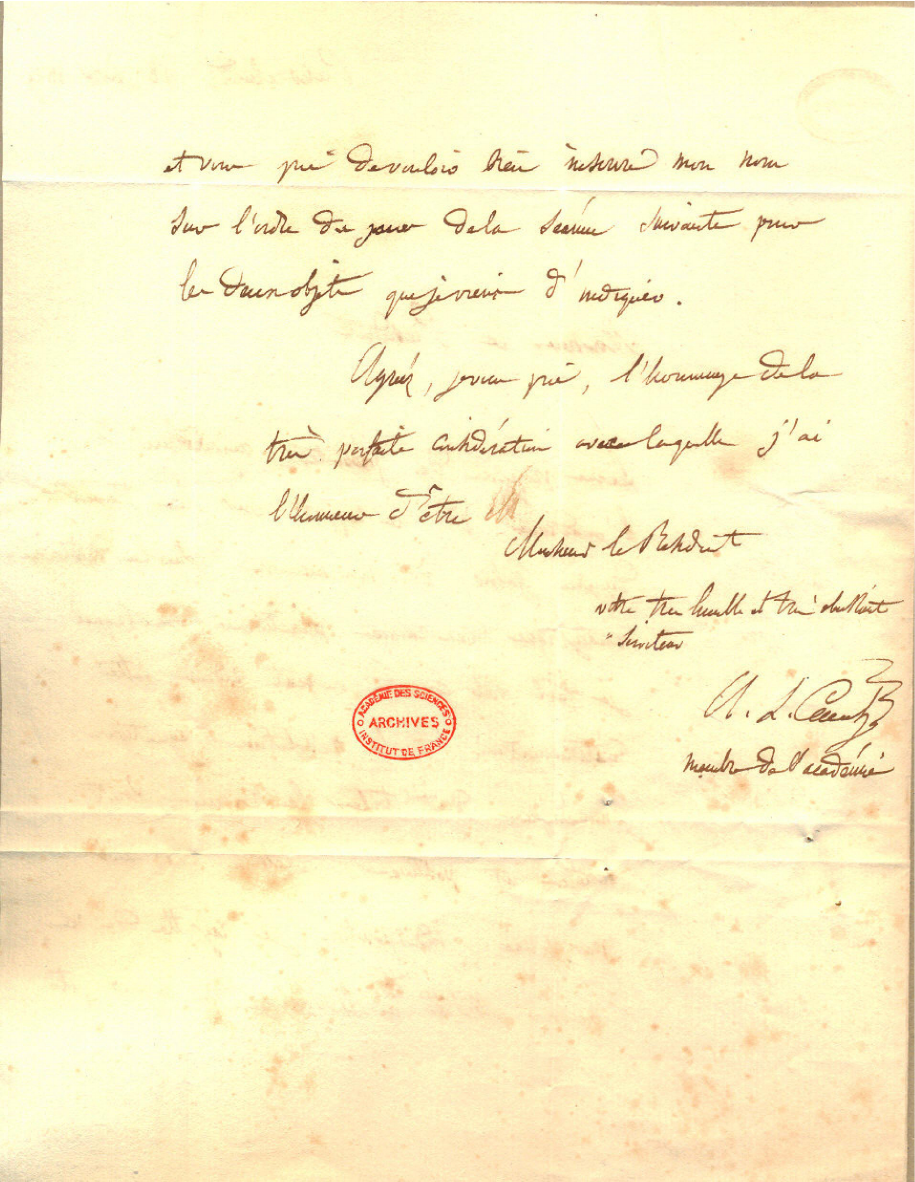}
    \caption{ Letter of Cauchy, page 2.\label{cauchy2} }
  \end{minipage}
\end{figure}

\medskip

 Ren\'{e}  Taton has analyzed with great care the events around this letter of Cauchy and conjectured that, after realizing the overlap between the works of Galois and Abel, Cauchy advised Galois to revise  the  manuscript that Galois had entrusted to him seven months earlier, and to present it to the Academy so that it could compete for the Grand Prix des Sciences Math\' ematiques.  In fact, late in 
 February 1830, Galois submitted to the ``Secr\' etaire Perp\' etuel"   at the Institute, Joseph Fourier, a revised version of his work for the Grand Prize.  But what happened next  was absolutely dramatic because Joseph Fourier, a  great mathematician universally known for the Fourier transform,  who was to report on Galois's paper,  died in May 1830, a few days after a fall down the stairs of his house. After his death, Galois's manuscript could not be found among his papers! Thus not only did Galois not get the prize (which was given in June 1830) that he might have deserved, but his manuscript got irretrievably lost. The prize was given to Jacobi and Abel, both eminent  mathematicians.   It was given to Abel posthumously since he had died in 1829.  Galois could not complain about not having gotten this great prize, but the loss of his manuscript was an awful setback. 
 \begin{quotation}
 
\noindent  {\it ``Il suffira de dire que mon
m\' emoire sur la th\' eorie des \' equations a \' et\' e d\' epos\' e en substance \`a l'Acad\' emie des
Sciences en f\' evrier 1830, que des extraits en avaient \' et\' e envoy\' es en 1829, qu'aucun
rapport ne s'en est suivi et qu'il m'a \' et\' e impossible de revoir les manuscrits."}\footnote{{\it ``It will suffice to say that my memoir on the theory of equations was submitted in substance to the Academy of Sciences in February 1830, that excerpts had been sent in 1829, that no report followed, and that it has been impossible for me to see the manuscripts again."} [Galois]}
\end{quotation}
 
 As his friend Auguste Chevalier wrote, the lack of attention given by the Institute to the first work  submitted to its judgment by Galois  brought  him a series of pains which, until his death,  were to follow one another with increasing intensity. Such indifference would have been enough to rid  anyone of 
any passion for  scientific work, but Galois was not overcome by it; his  powerful  character 
pushed him forward.
 
 \begin{figure}[H]
\begin{center}
\includegraphics[scale=0.8]{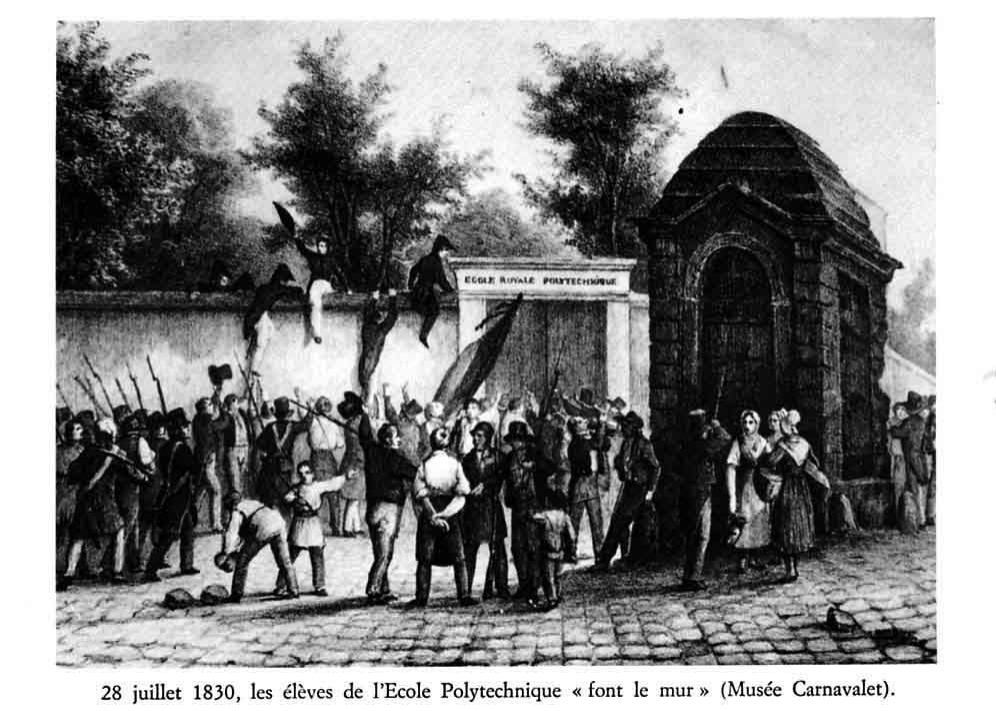}
\end{center}
\caption{École Polytechnique students scale the school walls to join the barricades.\label{elevsX} }
\end{figure}

\section{Political involvement}

   The month of July 1830 marks the beginning of Galois's  political involvement.     Figure~\ref{elevsX} shows that  
during the short-lived July Revolution of 1830, the polytechnicians were able
to join the barricades by illegally escaping from their school.
 In this crucial period (les Trois Glorieuses),
which saw  the transition from Charles X to Louis-Philippe
after the publication of the ``ordinances"\endnote{The first ordinance suspended the freedom of the press; the second dissolved the Chamber of Deputies; the third modified the system of elections to ensure a majority in favor of the king; the fourth called new elections for September.} on July 26,
Galois was a Normalien (much against his will after his two failures at the Polytechnique)
and like the other Normaliens was confined to the school. He tried in vain to escape on
the night of July 28 to 29, and from then on he harbored a
 tenacious grudge
against the director of the  \'{E}cole Normale, a certain Guigniaut, whom posterity has generously 
 forgotten and 
who quickly changed his mind when Louis-Philippe came to power. 
At the time, the ENS was very 
disciplined: two months without a confession was equivalent to 
expulsion from the school.

\medskip

Galois certainly had no sympathy for the church.
His father had committed suicide a year earlier, victim of attacks by a priest 
who did not hesitate to send anonymous letters falsely attributed to Galois’s father but written by the priest himself. 
 The burial of Galois's father 
 in Bourg-la-Reine saw this priest being pushed around by the 
good people in a scuffle. Agonizing after his fatal duel
at the end of May 1832, Galois refused the sacraments from a priest.

\medskip

In October 1830, Galois returned to the \'{E}cole Normale for the second year
but was already deeply involved in politics 
as a Republican, a party that was well to the 
left of the ``liberals".  He defended  with verve
the right of the masses in front of his
 ``horrified" family, and in November he joined the 
``Society of the Friends of the People", a revolutionary party
 whose motto was 
``Social progress and public good". But this overly idealistic party was  not able to play a major role  in politics
 and was  moreover infiltrated by the police.

\begin{figure}[H]
\begin{center}
\includegraphics[scale=0.1]{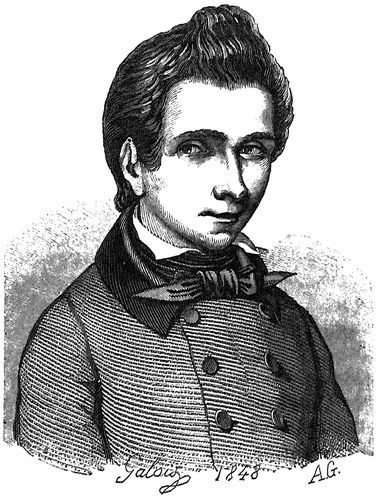}
\end{center}
\caption{Posthumous portrait of \'Evariste Galois
by his brother Alfred Galois (1848)\label{galois1} }
\end{figure}

The illusion that things could really change under
Louis-Philippe would be short-lived. At the \'{E}cole Normale, Galois
was quite different from the upstart bourgeois milieu of the students of the time 
and  he was the only Normalien to be a member of the 
 Society of the Friends of the People.  The 
other students were too concerned with their careers.
Isolated among his fellow students, a virulent critic of 
 the teaching provided by the school, Galois was punished with an 
 ``indefinite confinement''  which prevented him from joining the
meetings of the Friends of the People. He then  made  a serious decision 
 to make the conflict ``public" by publishing in a journal
 that was in favor of the republicans (in the spirit of 1793), 
``La Gazette des \' ecoles", a letter
 which ridiculed the director's attitude.

The letter was  signed 
``A student of the ENS", but nobody was  fooled.  It appeared on 
 December 5, and on the  9th Galois was  expelled ``provisionally" from the
 ENS. His dismissal was signed in January by Guigniaut and
Victor Cousin, with one of the arguments: lazy student!
This was despite the fact that Galois, by the age of 18, had already achieved 
mathematical results of incomparable significance which are 
the ``birth certificate'' of 20th-century mathematics. 

\medskip 
Deprived of a livelihood by his dismissal, Galois  
started a course in 
``Modern Algebra" with about forty listeners for the first class  in a small 
bookshop at 5, rue de la Sorbonne. 
Interestingly, although there is no street named ``Rue Galois" within the confines of Paris except beyond the ring road (even though the 5th arrondissement of Paris boasts numerous streets named after renowned scientists of the 19th century!), the name of the continuation of Rue de la Sorbonne
 is ``Rue
 Victor Cousin", the very individual who handled Galois's case and authorized his expulsion from the \'Ecole Normale!

   \section{Poisson} 
   
   Once Galois had been expelled from the ENS, there was another academic who wanted to help him. He was  Denis Poisson (1781-1840), who  is  well known for his many contributions to mathematics and physics including a partial differential equation in potential theory that is named after him. He convinced Galois to rewrite his manuscript and present it to the Academy. In fact he  and another mathematician,  Lacroix,  were  assigned  to write a report on Galois's  paper submitted to the Academy. This report, though negative and extremely disappointing for Galois,  is remarkable in its clarity and shows its authors made an effort to understand Galois's Memoir and compare it with the work of Abel. Here we have reproduced an English translation of the original report.  Let us  begin by examining Galois's letter to the president of the Paris Academy, written after he discovered that his submission had been lost. It's a letter expressing his dissatisfaction with the handling of his initial memoir, illustrating his frustration. As mentioned earlier,   at  Poisson's encouragement, he reconstructed his article from memory as best he could and submitted it again. This time, he did receive a report, written by Poisson and Lacroix, which we'll reproduce  below.

\begin{figure}[H]   \begin{center}
\includegraphics[scale=1.2]{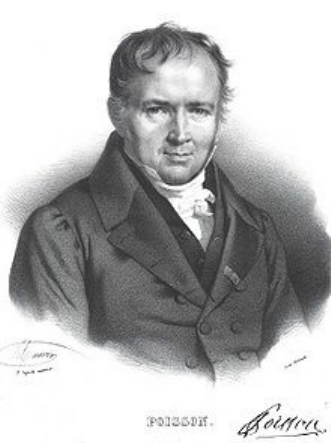}
\caption{Poisson.\label{poisson} }
\end{center}
\end{figure}

\medskip 

\begin{quote}
   {\it  Letter to the President of the Paris Academy of Sciences
\medskip

 31 March 1831
\medskip 

Mr. President,
\medskip

I dare to hope that Messrs. Lacroix and Poisson will not take it  badly  if I remind them of a memoir concerning the theory of equations with which they were entrusted three months ago.
\medskip

The research contained in this memoir was part of a work that I submitted last year for the Mathematics Grand Prize competition, in which I provided rules for determining whether an equation was solvable by radicals in all cases. Since this problem has appeared, until now, if not impossible, at least very difficult to geometers, the examination committee judged a priori that I could not have solved this problem, firstly because my name was Galois, and furthermore because I was a student. And the committee mislaid my memoir. I was informed that my memoir was lost. This lesson should have been enough for me. However, upon the  advice  of an honorable member of the Academy, I partially reconstructed my memoir and presented it to you. You see, Mr. President, that my research has undergone nearly the same fate as that of the circle-squarers up to this day. Will the analogy be carried to its conclusion? Please, Mr. President, put my mind at ease by inviting Messrs. Lacroix and Poisson to declare whether they have misplaced my memoir or if they intend to report on it to the Academy.
\medskip 

Accept, Mr. President, the homage of your respectful servant,

\medskip 
E. Galois}

\end{quote}

The honorable  member of the Academy  mentioned by Galois  was Poisson. Now let us read the report by Poisson and Lacroix:

\medskip 
 \begin{quote}    
{\it ``Messrs. Lacroix and Poisson make the following Report on Mr. Galois' Memoir concerning the Conditions of Solvability by Radicals:

The aim that the author has set out in this Memoir is to demonstrate a theorem which he states as follows:

For an irreducible equation of prime degree to be solvable by radicals, it is necessary and sufficient that, if any two of its roots are known, the others can be deduced rationally.

The author understands by irreducible equation an equation whose coefficients are rational, and which cannot be decomposed into other equations that also have rational coefficients. According to his proposition, the general equation of the third degree, for example, would be solvable, because, the sum of the three roots being equal to the coefficient of the second term taken with an opposite sign, each of them is rationally expressed by means of the other two. The notes found in Abel's papers, which were printed after his death in Mr. Crelle's Journal, volume V, page 345, contain a proposition similar to that of Mr. Galois, the statement of which is as follows:

`If three roots of any irreducible equation, whose degree is a prime number, are related in such a way that one of these roots can be rationally expressed by means of the other two, the equation in question will always be solvable by radicals.'

This statement differs from that of Mr. Galois in that the Norwegian geometer does not say that the condition in question is necessary, but only that it is sufficient for the equation to be solvable; and it does not seem that he considered it indispensable; for we find in the cited notes another proposition relating to the resolution of a numerous class of equations that may not satisfy this condition. It also does not appear that this proposition was the one he referred to in this passage of a letter written to Mr. Legendre, and published after Abel's death in the Journal of Mr. Crelle, volume VI, page 80:
`I have been fortunate enough,' he said, `to find a rule with the help of which one can determine whether any proposed equation is soluble or not by radicals. A corollary of my theory shows that generally it is impossible to solve equations of degree higher than the 4th.'  We do not know if Abel left a manuscript of this theory; it has not yet been printed, nor has the proof of the theorem analogous to the one addressed in this Report, which would entirely belong to Mr. Galois if he managed to establish it in a satisfactory manner. 
 However, it should be noted that it does not contain, as the title of the Memoir promised, the condition for solvability of equations by radicals; for even if Mr. Galois's proposition is assumed to be true, one would hardly be any closer to knowing whether a given equation, whose degree is a prime number, is solvable or not by radicals, since one would first need to ascertain whether this equation is irreducible, and then if one of its roots can be expressed as a rational function of two others. The condition of solvability, if it exists, should be an          external characteristic that could be verified by inspecting the coefficients of a given equation, or at most by solving other equations of a lower degree than that of the one proposed. Be that as it may, we have made every effort to understand Mr. Galois's demonstration.        His arguments are not clear enough, nor developed enough for us to judge their accuracy, and we are not in a position to give an idea of them in this Report.      The author announces that the proposition which is the special subject of his Memoir is part of a general theory susceptible to many other applications. Often it happens that the different parts of a theory, by mutually enlightening each other, are easier to grasp as a whole than individually. We can therefore wait until the author has published his entire work to form a definitive opinion; but in the state in which the part he submitted to the Academy is now, we cannot propose that you give it your approval."}
\end{quote}

There is an interesting epilogue to this report of Poisson.  Indeed the precise wording of Abel in the letter he wrote to Crelle on October 18, 1828, as given in his {\it \OE uvres compl\`etes} (1881, tome 2, p. 270), is:
\begin{quote} {\it ``Si trois racines d'une équation quelconque irréductible d'un degré marqué par un nombre premier, sont liées entre elles de la manière que l'on pourra exprimer l'une de ces racines rationnellement en les deux autres, l'équation sera toujours résoluble par radicaux."}
\end{quote}
The report quotes it from the notes of Abel that Crelle printed after his death in volume 5 of his Journal.
This wording was criticized by L. Sylow, who wrote:\endnote{L. Sylow,  Les études d'Abel et ses découvertes, in Niels Henrik Abel, Mémorial publié à l'occasion du centenaire de sa naissance, Christiania. Grøndahl et Søn, 1902.}
\begin{quote} {\it ``Abel s'est toutefois exprimé inexactement ou au moins peu clairement, et a sans doute voulu dire que toutes les racines devaient pouvoir s'exprimer rationnellement en fonction de deux d'entre elles, toujours les mêmes. Prise rigoureusement à la lettre, la proposition est inexacte, car il existe une classe d'équations à laquelle elle ne s'applique pas, tout au moins lorsque le degré est de la forme $2^k-1$."}
\end{quote} 
In a {\it Comptes Rendus} note,\endnote{P. Deligne, Le critère d'Abel pour la résolubilité par radicaux d'une équation irréductible de degré premier, C. R. Mathématique 359 (2021), no.  7,  919-921.} P. Deligne shows that, contrary to the claim of Sylow, the statement of Abel is perfectly correct, read as: for every choice of three roots, one of them is rational in the other two; and the proof follows from Galois theory!

%  \begin{figure}[H]   \begin{center}
%\includegraphics[scale=0.9]{rapportpoisson1.eps}
%\end{center}
%\caption{Galois.\label{desargues} }
%\end{figure}  \begin{figure}[H]   \begin{center}
%\includegraphics[scale=0.9]{rapportpoisson2.eps}
%\end{center}
%\caption{Galois.\label{desargues} }
%\end{figure}  \begin{figure}[H]   \begin{center}
%\includegraphics[scale=0.9]{rapportpoisson3.eps}
%\end{center}
%\end{figure}
%\centerline{Quoi qu'il en soit nous avons fait tous nos efforts}
%\begin{figure}[H]   \begin{center}
%\includegraphics[scale=0.9]{rapportpoisson4.eps}
%\end{center}
%\caption{Galois.\label{desargues} }
%\end{figure}
%\centerline{}
    
\section{The last year}

The report of Poisson  and Lacroix was a cruel setback for Galois. It is unclear when he received this report, which was written on the 4th of July, and he might well have gotten it only in October while he was in jail.  He wrote by hand on the cover sheet of his returned manuscript, ``Oh! Cherubins". In fact on the 14th of July he was arrested at the head of a demonstration and 
 spent most of the last year of his life in the jail 
 of Sainte-P\' elagie, where the atmosphere of noisy drinking
  was hardly conducive to intellectual work.  The French poet and writer G\'erard de Nerval met Galois there.
 Many  probably imagine that while  in jail, at least Galois   could think quietly, but in fact it wasn't like that at all. Galois was among other prisoners in   rather horrible  conditions.  For instance at some point  the other prisoners induced him to drink very strong liquor (which had been brought illegally into the jail) and after bravely drinking,  Galois became seriously ill. 
In any case he was in poor health, and was transferred from the jail in March 1832 to the nursing home of Mr. Faultrier in Paris, where he remained a prisoner on parole. There was an epidemic of cholera at this time and his release from jail could well be related to the desire to empty the prison as much as possible  to avoid too much damage. 
  So he was put in a nursing home, {\it  la maison Faultrier}, and there, he  fell in love with a girl, not aware that she was already with someone else. 
 Eventually it all ended up in a duel. The circumstances of the duel are unclear;  according to one account, after being shot in the belly Galois was left in the field where the duel took place until a peasant brought him to H\^opital Cochin.  Galois refused to see a priest and died the next day.  
 
 \medskip
 
 It is  certainly not true that Galois found all his results the day before his duel.  Obviously he   continued to think about mathematics to the end.  He kept doing math while he was in such abominable circumstances. To   his sister, who saw him in prison, he looked like a man of fifty while in reality he was only 20 years old.
     
\medskip 

But the glory of  Galois lives on.  His  brilliance and passion for mathematics were extinguished too soon. Yet his legacy, immortalized in his revolutionary contributions to mathematics, continues to inspire generations of mathematicians. Though his life was tragically brief, his genius and his new style of doing mathematics
 forever changed algebra and in fact all of mathematics.

    \section{On the meaning of ambiguity}
    
    In order to get familiar with the notion of {\it ambiguity},  let us go back to the discovery of complex numbers 
and the way they have been thought about since then. Real numbers are concretely defined and their structure, 
either as an ordered set or as a topological space, is a byproduct of their structure as a field. A real number is non-negative if and only if it is a square, and the relation $x\leq y$ among real numbers is equivalent to the non-negativity of $y-x$. The topology of the real numbers is generated by open sets given by open intervals $(x,y)$ and is thus a byproduct of the field structure. It follows that the field $\R$ of real numbers is rigid; it does not admit any non-trivial automorphism. It is this rigidity that prevents us  from  having  any idea of what ``ambiguity'' means when dealing with real numbers  and which turns them into concrete entities. After Rafael Bombelli introduced the complex numbers, they later came to be thought of as points in the real plane (Wessel, Argand, Gauss), and in fact Bombelli was already using planar geometry ideas of continuity when concretely constructing cube roots of complex numbers, as required in the formula for the solutions of the cubic equation. 

\medskip
The new fundamental fact which is hidden in this representation of complex numbers as pairs of real numbers is that this structure of two-dimensional vector space over $\R$ is by no means a byproduct of the field structure of $\C$. Let us now explain in what sense this considerably alters the inert picture that we are used to when thinking about complex numbers and in which sense we should think of them, when working at the purely algebraic level, as jumping around unless they are rational numbers. The places where they can ``jump to'' are specified by Galois theory,  which  turns them into ambiguous entities from the start. This inherent effervescence of complex numbers at the purely algebraic level contrasts sharply with the rigidity of real numbers and seems to contradict the latter. After all one naively thinks that one can recover $\R\subset \C$ as the fixed points of complex conjugation! The problem with this idea is that there is no way to single out the automorphism of $\C$ given by complex conjugation in a purely algebraic manner. One might think that requiring that it is an involution $\sigma\in {\rm Aut}\C$, $\sigma^2=\id$, and that its fixed points have all properties of the field $\R$ would be enough to pin down complex conjugation, but this is wrong. If it were true, the only automorphisms of $\C$ would be the $\R$-linear ones, \ie the identity and the complex conjugation.  Galois theory tells us that, on the contrary, the group ${\rm Aut}\C$ of automorphisms of the field $\C$  is so huge that the only elements of $\C$ which are fixed by all automorphisms are the rational numbers!

\medskip 
This means that when we visualize the field $\C$ in terms of the extension of degree $2$ of $\R$, we have already broken the 
huge symmetry group ${\rm Aut}\C$ of automorphisms of the field $\C$. The great difficulty comes then from the impossibility of  effectively constructing  any non-trivial automorphism of $\C$ apart  from  complex conjugation. Indeed it is an exercise using the automatic continuity of measurable characters of locally compact groups to show that the only non-trivial measurable automorphism of the field $\C$ is complex conjugation\endnote{It is enough to show that measurable additive group homomorphisms $f:\R^2\to \R^2$ are automatically continuous. The closure of the graph $G$ of $f$ is a divisible closed subgroup of $\R^4$, hence a vector subspace, which contains points $(0,v)$ with $v\neq 0$ unless $f$ is continuous, but this contradicts the continuity of $\chi\circ f$ for characters $\chi$ of $\R^2$. As André Weil writes, in his 1940 monograph, {\it L'intégration dans les groupes topologiques et ses applications} (Chapitre IV, §18): ``D'ailleurs, lorsqu'il s'agit de représentations linéaires, la continuité est une conséquence de la mesurabilité", and he gives a simple general proof of the automatic continuity of measurable representations of locally compact groups.}. This means that even though the group ${\rm Aut}\C$ admits the rational numbers as its only fixed points, it is impossible to visualize its elements whose existence is proved using the axiom of choice. For instance, for an irreducible cubic equation in the ``casus irreducibilis'' one can order the three real roots as $\alpha<\beta<\gamma$ and get the impression that this resolves any ambiguity between them.  However, since the Galois group acts transitively on the roots, there exists another way to embed the field $\R$ of real numbers as a subfield of $\C$ such that $\C$ is a two-dimensional vector space over it, and the three roots are in this real subfield but their order is different!

\medskip 
In other words when we locate the roots of an irreducible equation as complex numbers, we have already broken the symmetry group ${\rm Aut}\C$ of automorphisms of the field $\C$.

      \section{The theory of ambiguity, mastering an equation}
     By mastering an equation we mean being able to completely understand which relations exist between its roots. Galois is very precise in that respect and writes (see a fragment, page 103, of the complete works of Galois  concerning the memoir of February 1830):

\begin{quotation}
\noindent {\it ``Remarquons que tout ce qu'une \'equation num\'erique peut avoir de particulier, doit provenir de certaines relations entre les racines. Ces relations seront rationnelles dans le sens que nous l'avons entendu, c'est-\`a-dire qu'elles ne contiendront d'irrationnelles que les coefficients de l'\'equation et les quantit\'es adjointes. De plus ces relations ne devront pas \^etre invariables par toute substitution op\'er\'ee sur les racines, sans quoi on n'aurait rien de plus que dans les \'equations litt\'erales. Ce qu'il importe donc de conna\^itre, c'est par quelles substitutions peuvent \^etre invariables des relations entre les racines, ou ce qui revient au m\^eme, des fonctions des racines dont la valeur num\'erique est d\'eterminable rationnellement."}\endnote{{\it English translation: ``Note that anything particular about a numerical equation must come from certain relations between the roots. These relations will be rational, in the sense in which we have understood it, that is to say that the only irrationals they will contain are the coefficients of the equation and the adjoined quantities. Moreover, these relations must not be invariable under every substitution performed on the roots, otherwise we would have nothing more than in the literal equations. What is therefore important to know is under what substitutions relations between the roots can be invariable, or what comes to the same thing, functions of the roots whose numerical value is rationally determinable."}}
\end{quotation}
   
 \subsubsection{Locating the roots}  Given a polynomial equation with rational coefficients,  the very first step in its understanding is to locate its roots in the complex plane. One can see how many roots are real by plotting the graph of the polynomial.  In fact Charles Sturm (1803-1855), a contemporary of Galois who played an important role in helping Galois to publish his paper on finite fields, gave an explicit criterion to compute the number of real roots in a given interval $[a,b]\subset \R$.

\medskip
 For instance all the roots of the equation $1+3 x-3 x^2-4 x^3+x^4+x^5=0$ are real, as can be seen by plotting the graph of the polynomial as in Figure \ref{realroots}:
   \begin{figure}[H]
\begin{center}
\includegraphics[scale=0.6]{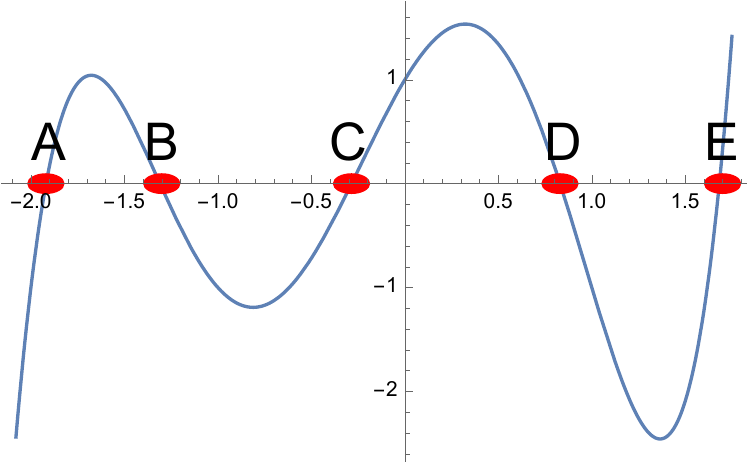}
\end{center}
\caption{In red the 5 roots of the equation $1+3 x-3 x^2-4 x^3+x^4+x^5=0$. The roots are labeled $A$ to $E$ from left to right.\label{realroots} }
\end{figure}
   Once the roots have been located one can label them and it would appear that by doing so one has eliminated any ambiguity between them. To get an idea of the power of the {\it theory of ambiguity} let us explain, before entering into  the detailed description of the theory, why, using it, one can rule out a numerical relation between the roots such as 
  \begin{equation}\label{numrel}
   E= 4\, C^2+2\, D^2
   \end{equation}
   or more generally of the form $E= \alpha C^2+\beta D^2$ where $\alpha, \beta$ are positive rational numbers. The point is that, in a non-obvious way, there is a group (here the cyclic group of order $5$) that permutes transitively the roots of the equation while preserving any rational algebraic relation between them. Thus the relation \eqref{numrel} would still hold with any of the roots in place of $E$ and would imply that all roots are positive, which is false. In other words the mere existence of the group of ambiguity allows one to conclude without any computation that a relation like \eqref{numrel} is impossible.

\subsubsection{Auxiliary equation, breaking the symmetry}

The removal of ambiguity between the roots of an equation obtained by locating the roots in the complex plane (or the real line) is not ``algebraic'' and, in the footsteps of Lagrange, the 
 strategy due to Abel and Galois consists in maximally breaking  {\em  in an algebraic manner} the symmetry
between the  roots  of  a polynomial  equation
\begin{equation}
\label{Galbasic} P(x) = 0
\end{equation}
of degree $n$  with coefficients in $\Q$. We  can take the roots
\begin{equation}
\label{Galeq2.2} \cR=\{ \alpha \in \C: \, P(\alpha)=0\}
\end{equation}
of \eqref{Galbasic} in $\C$. We  assume the roots  to be all distinct
so that the cardinality of $\cR$ is $\# \cR=n$. Equivalently, the
{\it discriminant} of $P$ is $\neq 0$. The  discriminant of $P$ (taken monic) is the
square of the Vandermonde determinant; it is rational in the
coefficients of $P$. The next Lemma is stated by both Galois and Abel and can be traced back to Lagrange's  memoir we discussed earlier in this chapter.

\medskip 

{\bf Lemma (Abel-Galois).}	
\label{Gallm1} {\it Consider a polynomial equation \eqref{Galbasic} as
above.
\begin{enumerate}
\item  There exists a rational function $V (x_1 , x_2 , \ldots , x_n)$,
of $n$ variables, with coefficients in $\Q$, such that $V (\alpha_1, \ldots , \alpha_n)$ takes
$n!$ different values under the permutations of the $n$ roots
$\alpha_j \in \cR =\{ \alpha_1,\ldots,\alpha_n \}$.
\item With $V$ as above, there exists a rational  function $R(z)$
with coefficients in $\Q$ such that $\alpha_1 = R(\xi)$ for $\xi=V
(\alpha_1, \ldots , \alpha_n)$.
\end{enumerate}}

\medskip 
\proof (1) We take $V(x_1 , x_2 , \ldots , x_n) = \sum \, \lambda_j
\, x_j$ with $\lambda_j \in \Q$. Consider then two
distinct permutations $\sigma\neq\tau$ of the points $\{
\alpha_1,\ldots,\alpha_n \}$ of $\cR$. The equality
\begin{equation}\label{Galperminv}
V(\sigma(\alpha_1),  \ldots , \sigma(\alpha_n)) = V(\tau(\alpha_1) , \ldots ,
\tau(\alpha_n))
\end{equation}
determines, the roots being distinct, a linear subspace $H_{\sigma,\tau} \subset \Q^n$ of
codimension at least $1$ of the space $\Q^n$ of coefficients
$\lambda_j$. Since a finite collection of hyperplanes in $\R^n$
cannot cover the dense subset $\Q^n \subset \R^n$, one can choose
the $\lambda_j$ so that none of the equalities \eqref{Galperminv}
hold, for $\sigma\neq\tau$ in $S_n$.

(2) Consider the polynomial
\begin{equation}
\label{Galxsi} Z(X) = \prod_{\sigma} (X - V(\alpha_1 ,
\sigma(\alpha_2), \ldots , \sigma(\alpha_n)))
\end{equation}
where $\sigma\in S_{n-1}$ ranges through all permutations of the
$n-1$ roots $(\alpha_2 , \ldots , \alpha_n)$. Since the symmetric
functions of these $n-1$ roots are polynomials in $\alpha_1$ and the
symmetric functions $s_j$ of $(\alpha_1 , \alpha_2 , \ldots ,
\alpha_n)$, the same holds for all the coefficients $c_k(\alpha_1)$
of the polynomial $Z(X)=\sum c_k\,X^k$. Let $\xi$ in the algebraic closure $\overline{\mathbb{Q}}$ of $\mathbb{Q}$ be given by
$V (\alpha_1, \alpha_2, \ldots, \alpha_n)$ (the Galois resolvent of Section~\ref{GalLagrange}) and consider the  two
equations in $x$
\begin{eqnarray}
\label{Galeq2.3}
&&P(x)=0  \nonumber \\
&& Q(x)=\sum c_k(x)\,\xi^k=0\, .
\end{eqnarray}
They are fulfilled by construction for $x=\alpha_1$, but the point
is that $\alpha_1$ is their only common root in $\overline{\mathbb{Q}}$. Indeed, the roots of $P$ are the $\alpha_j$ and
one has (with $j=2$ for instance)
$$
\sum c_k(\alpha_2)\,X^k=\,\prod_{\sigma} (X - V(\alpha_2 ,
\sigma(\alpha_1), \sigma(\alpha_3), \ldots , \sigma(\alpha_n)))
$$
where $\sigma$ ranges through all permutations of the $n-1$ roots
$(\alpha_1, \alpha_3, \ldots, \alpha_n)$. Thus, using the first part
of the lemma one gets that $\sum c_k(\alpha_2)\,\xi^k\neq 0$ and
$\alpha_2$ is not a root of the equation $Q(x)=\sum
c_k(x)\,\xi^k=0$.

\medskip

One then applies  the  Euclidean algorithm to compute the greatest
common divisor of the pair of polynomials $P,Q$.  It is a polynomial
of degree $1$ whose only root is $\alpha_1$. This determines
$\alpha_1$ as a rational function of $\xi$ with coefficients that
are rational in the $s_j$ and the coefficients $\lambda_j$ of the
linear form $V$.
\endproof

\begin{figure}[H]
\begin{center}
\includegraphics[scale=0.55]{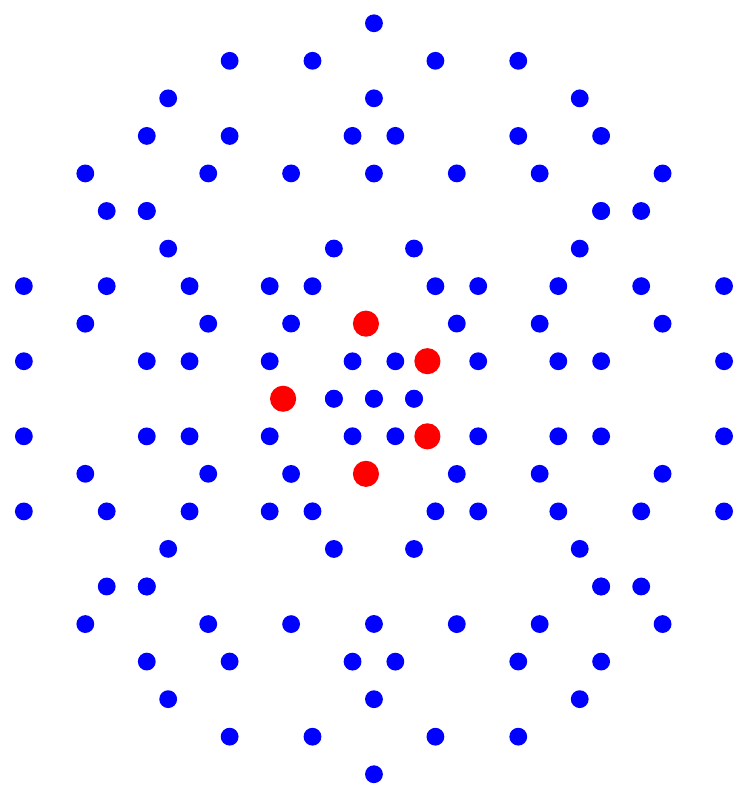}
\end{center}
\caption{In red the 5 roots of the equation $3-2x+x^2+x^5=0$ and in blue the  120 roots of the auxiliary equation $W=0$ defined below, for $V=x_1+2x_2+3x_3+4x_4+5x_5$.\label{locroots} }
\end{figure}
\begin{figure}[H]
\begin{center}
\includegraphics[scale=0.8]{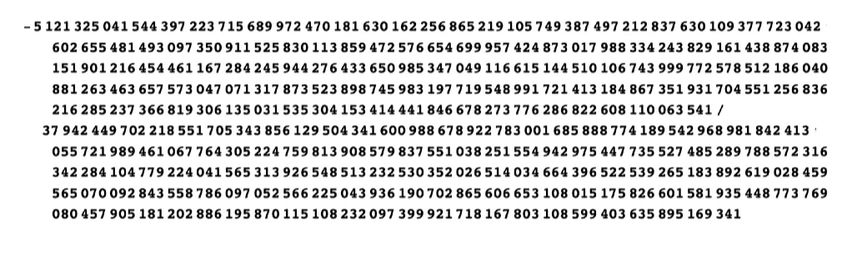}
\end{center}
\caption{Rational number which is the constant term in the explicit computation of $R_1 (\xi)$ for the polynomial equation $3-2x+x^2+x^5=0$.\label{diffcomp} }
\end{figure}

   In a similar way one gets $\alpha_2 = R_2 (\xi)$, $\alpha_3 = R_3
(\xi)$, \ldots, where all these rational functions differ only by
the use of permuted values of the coefficients $\lambda_j$.
It is interesting to note that the proof of the above Lemma  gives
in fact a universal form for $R$ as a
 rational function $R=R(\xi,(s_j),(\lambda_k))$. Its explicit form is
very complicated and it is  a nice exercise in computer skill to
work it out for small values of $n$. To give an idea of the difficulty of the explicit computations in the time of Galois we show in Figure \ref{diffcomp} the rational number which is the constant term of the  polynomial expression of $R_1 (\xi)$ modulo $W_1$ for the polynomial equation $3-2x+x^2+x^5=0$, when taking  
$$V(x_1 , x_2 , \ldots , x_5) = x_1+2 x_2 + 3 x_3+ 4 x_4 +5x_5.$$

The fact  that explicit
computations get quickly out of control  is typical of Galois
theory, but as Galois insists, there is no point in getting lost in
these computations; instead, as he puts it, the goal is:

 \begin{quote} {\em ``Sauter \`a pieds joints sur les
calculs; grouper les op\'erations, les classer suivant leurs
difficult\'es et non suivant leurs formes; telle est suivant moi, la
mission des g\'eom\`etres futurs.''}\footnote{{\it ``To jump  with both feet on the
calculations; to group the operations, to classify them according to their
difficulties and not according to their forms; such is, in my opinion, the
mission of future  mathematicians."}} \\
― \'Evariste Galois
\end{quote}

\subsubsection{Tautological solving}
 One then considers the polynomial
\begin{equation}
\label{Galeq2.6} W(x) = \prod_{\sigma} (x - V(\sigma(\alpha_1) ,
\sigma(\alpha_2) , \ldots , \sigma(\alpha_n))),
\end{equation}
where $\sigma\in S_n$ ranges through all permutations of the $n$
roots $\{ \alpha_1, \ldots, \alpha_n\}$ of \eqref{Galbasic}. The coefficients of the polynomial $W(x)$ are symmetric functions of the  $n$
roots $\{ \alpha_1, \ldots, \alpha_n\}$ of \eqref{Galbasic} and hence can be computed in terms of the coefficients of \eqref{Galbasic}. In general the polynomial $W(x)$ is not irreducible and decomposes 
into irreducible polynomials in the form 
\begin{equation}
\label{Galdec} W = \prod_i W_i.
\end{equation}
At this point one gains full control of all possible rational relations between the roots $\{ \alpha_1, \ldots, \alpha_n\}$ of \eqref{Galbasic} by applying a mathematical tautology which is that any irreducible polynomial equation $F(x)=0$ can be trivially solved by considering  the quotient of the ring of polynomials  $\Q[x]$ by the ideal of multiples of $F(x)$:
\begin{equation}
\label{Galtaut} K:=\Q[x]/\left(\Q[x] \, F(x)\right).
\end{equation} 
Then by construction the element $x\in K $ fulfills the equation $F(x)=0$. This tautological way of solving an equation acquires tremendous power when applied to an irreducible factor $W_1$ of \eqref{Galdec}. One can experience this concretely starting with an equation of degree $5$ and using a computer to perform the following operations:
\begin{enumerate}
	\item Determine a linear form $V$ fulfilling the Lemma of Abel-Galois above.
	\item Determine the irreducible factor $W_1$ of \eqref{Galdec} having $\xi$ as a root.
	\item Compute the polynomial expressions (modulo $W_1$) of the $R_j(\xi)$.
	\item Check that when one works modulo $W_1$, the $R_j(\xi)$ give all the roots of \eqref{Galbasic}.
	\item Use the above framework to test any rational relation between the roots of \eqref{Galbasic}.
\end{enumerate}
What is gained in this process with respect to the numerical knowledge of the roots of the equation is that the computer can decide if a given rational relation between the roots is fulfilled exactly or not! This provides the feeling of having gained total control  over  the roots of the equation \eqref{Galbasic}.
 
\subsubsection{The Galois group}

Galois associates to the decomposition \eqref{Galdec}
of $W$ into irreducible polynomials over $\Q$ the group $G$ of
permutations of the roots of \eqref{Galbasic} given by
\begin{equation}
\label{Galgroup}
\begin{array}{cccc}
(R_1(\xi),& R_2(\xi),& \cdots, & R_n(\xi)) \\[2mm]
(R_1(\xi_2),& R_2(\xi_2),& \cdots, & R_n(\xi_2)) \\[2mm]
&& \cdots & \\[2mm]
 (R_1(\xi_d),&  R_2(\xi_d),& \cdots,& R_n(\xi_d)) \end{array}
\end{equation}
where $\xi_1,\ldots,\xi_d$ are the $d$ roots of the irreducible factor $W_1$ of
\eqref{Galdec} containing $\xi$ as the root $\xi_1$.

He explicitly writes  the definition of a group of
permutations and characterizes the group of permutations described
above in the following form.

\medskip 

{\bf Theorem (Galois).}\label{Galpermgroup} 
{\it The set of permutations \eqref{Galgroup} forms a group $G$ which is
uniquely characterized as the only group of permutations  of the
roots with the following property:\newline
For any rational function $R\in \Q(x_1,\ldots,x_n)$
\begin{equation}
\label{Galgroupchar} R((\alpha_j))\in \Q \Leftrightarrow
R(\sigma(\alpha_1),\ldots,\sigma(\alpha_n))=R(\alpha_1,\ldots,\alpha_n),
\ \forall \sigma \in G\,.
  \end{equation}	}

\medskip 

This characterization clearly shows that the group $G$ does not
depend upon the explicit choice of the function $V$ in the Lemma of Abel-Galois  we proved  above.

\medskip

{\bf Theorem (Galois).} \label{Galpermgroup2} 
{\it If we adjoin to a given equation
the root $r$ of an auxiliary irreducible equation,

\begin{itemize}
\item  One of two things will happen:
either the group of the equation will not be changed;
or it will be divided into $p$ groups 
each belonging to the proposed equation respectively when
one adjoins each of the roots of
the auxiliary equation.

\item  These groups will enjoy the remarkable property
 that one will pass from one to the other
by operating
the same substitution of letters in all permutations of the first.
\end{itemize}}
Here $p$ is the degree of the auxiliary equation, assumed prime: Galois wrote ``de degr\'e $p$ premier'' and struck it out. Galois's `groups' here are sets of arrangements, cosets in modern terms.

\medskip 

In the letter he wrote on the night preceding his fatal duel,  Galois clearly distinguishes 
between subgroups and normal subgroups.  He writes: 
\begin{quote}{\it ``In the theory of equations, I have studied  in which cases the equations are solvable by radicals, which has provided me with an opportunity to go into this theory in depth and describe all possible transformations on an equation, even when it is not solvable by radicals.

All this can be put in three papers.
The first one is written, and, in spite of what Poisson has said, I stand by it, with the corrections that I have made to it.

The second contains rather interesting applications of the theory of equations. Here is a summary of the most important ones:
1. According to the propositions II and III of the first paper, one sees a great difference between adjoining, to an equation, one of the roots or all the roots of an auxiliary equation.
In both cases, the group of the equation can be partitioned by adjunction into groups such that one can pass from one to another by one and the same substitution; but the condition that these groups have the same substitutions is certain to hold only in the second case. This is called proper decomposition.

In other words, when a group $G$ contains another, $H$, the group $G$ can be partitioned into groups each of which is obtained by operating on the permutations in $H$ one and the same substitution, in such a way that,
$$
G=H+H S+H S^{\prime}+\cdots
$$

And we can also partition it into groups which all have the same substitutions, such that
$$
G=H+T H+T^{\prime} H+\cdots
$$

These two types of decompositions generally do not coincide. When they do coincide the decomposition is said to be proper.

It is easy to see that, when the group of an equation is not susceptible to any proper decomposition, however well we might have transformed this equation, the groups of the transformed equations will always have the same number of permutations.

On the contrary, when the group of an equation is susceptible to a proper decomposition in such a way that we can decompose it into $M$ groups of $N$ permutations, we can resolve the given equation by means of two equations: one will have a group of $M$ permutations and the other, one of $N$ permutations.

Hence when we would have exhausted all possible proper decompositions on the group of an equation, we arrive at groups which can be transformed but for which the number of permutations will always be the same." }\end{quote}
He has thus arrived at the notion of simple group.  He then goes on to identify those which are solvable:

\begin{quote} {\it ``If each of these groups has a prime number of permutations then the equation will be solvable by radicals; otherwise, not."}\end{quote}

and identifies the non-solvable simple group of smallest order as the alternating  group $A_5$: 

\begin{quote}  {\it ``The smallest number of permutations that an indecomposable group can have, when this number is not a prime number, is $5\times 4 \times 3$."}\end{quote} 

\subsubsection{Primitive equations}
To account fully   for  the properties of an equation one needs to encode the action of the Galois group $G$ on the finite set $\Omega$ of roots of the equation. 
 Galois had defined in a very short previous paper entitled {\it Analyse d'un Mémoire sur la résolution algébrique des équations} in April 1830,  {\it Bulletin des Sciences mathématiques de M. Férussac}, t. XIII, p. 271,
 the notion of primitive equation as follows:
\begin{quote} {\it ``On appelle équations non primitives les équations qui, étant, par exemple, du degré $m n$, se décomposent en $m$ facteurs du degré $n$, au moyen d'une seule équation du degré $m$. Ce sont les équations de M. Gauss. Les équations primitives sont celles qui ne jouissent pas d'une pareille simplification."}\footnote{{ \it ``We call non-primitive equations those equations which, for example, being of degree $m n$, decompose into $m$ factors of degree $n$, by means of a single equation of degree $m$. These are Mr. Gauss's equations. Primitive equations are those that do not enjoy such simplification."}}
\end{quote}
A natural interpretation of Galois's definition is in terms of the category of actions of $G$ on finite sets.  Given two such actions,  a morphism from one to another is just a $G$-equivariant map of sets.  Such a morphism induces on the first action an equivalence relation which is invariant under $G$ and conversely such an equivalence relation defines a morphism to the action on the quotient set.  A transitive action is primitive when it does not admit any non-trivial quotient.   

\medskip 
Peter M. Neumann discusses in his paper  ``The Concept of Primitivity in Group Theory and the Second Memoir of Galois'' another possible meaning of the notion of primitivity, but  the two notions agree in the solvable case, which is the topic of the second memoir of Galois entitled ``Des équations primitives qui sont solubles par radicaux''. In fact, as we shall explain below,  Galois's condition that the group lies in the group $\Sigma(q)$ defined below does not hold if one applies these definitions of primitivity.     The work of Bertram Huppert\footnote{Bertram Huppert, 
{\it Zweifach transitive, auflösbare Permutationsgruppen. }(German) Math. Z. 68 (1957), 126--150.} in 1957, discussed below, shows that Galois was probably using a stronger notion of primitivity which is double transitivity of the action of the Galois group on the roots of the equation. To explain these points we first need to explain Galois's discovery of finite fields.

   \section{Galois fields}

    In a short article entitled  {\it On the theory of numbers},  first published in June 1830 in {\it Bulletin des Sciences mathématiques de M. Férussac}, t. XIII, p. 428 (année 1830, cahier de juin), 
Galois introduced and classified  the finite fields. This is one of  the   few papers of  Galois  that  were  published before  his death. The introduction of these fields   was a major achievement as  they  turned out to be fundamental  for modern number theory and also for applications of number theory to areas like cryptography or quantum computing.   These fields are now denoted by $GF (q)$ (for Galois fields) or 
$\F_q$ for $q=p^n$, where $p$ is a prime number and $n$ is any  positive integer. The case $n=1$  was already introduced by Gauss in his  celebrated book {\it Disquisitiones Arithmeticae} published in  1801.  
In this paper Galois shows that  to construct $\F_q$
it is sufficient to adjoin, to $\F_p$, roots of unity, more precisely  solutions of the  equation 
$$X^{q}-X=0, $$
 and that any polynomial equation over $\F_p$
is completely solved in some $\F_q$.  
He calculates the Galois group of $\F_q$
over  $\F_p$  and shows that it is a  cyclic group generated by
the ``Frobenius'' $x\to x^p$.  In fact he goes much further as we shall see below. Here are  Galois's  opening paragraphs. Note that $Fx$ means 
$F(x),$ etc.:
    \begin{quotation}
\noindent {\it
``When one agrees to treat as zero all quantities in algebraic calculations which
are multiplied by a given prime number $p$, and under this convention one looks for
the solutions of an algebraic equation  $F x=0$, which Mr Gauss writes using the
notation $ F x \equiv 0$,  it is customary to consider only integer solutions to this sort of
question. Having been led by a particular line of research to consider incommensurable solutions I have come across some results that I believe to be new.

\medskip 

Let $ F x  =0$ be such an equation or congruence, and let $p$  be the modulus. First
let us suppose for simplicity that the congruence in question does not admit any
commensurable factors, that is to say, that one cannot find 3 functions  $\varphi x, \psi x, \chi x$ 
such that\newline
$ \quad \quad \quad \quad \quad \varphi x \cdot  \psi x = F x + p \chi x.$\newline 
In this case, then, the congruence will have no integer root, nor even any incommensurable roots of lower degree. One must therefore think of the roots of this
congruence as a species of imaginary symbols because they do not answer questions
about whole numbers, symbols whose deployment in calculations will often be just
as useful as that of the imaginary $\sqrt{-1}$  in ordinary analysis.\newline
It is the classification of these imaginaries, and their reduction to the smallest
possible number, that will occupy us.}"\footnote{{\it On the theory of numbers,}  \'Evariste Galois.}
\end{quotation}

Galois explains in his paper  {\it On the theory of numbers}  how to associate to the finite field $\F_q$ (where $q=p^n$ is a prime power) the solvable group $\Sigma(q)$ which is the semi-direct product of the affine group of $\F_q$ by powers of the Frobenius automorphism. 
He then states that in order for a primitive equation of degree $q$ to be solvable by radicals it is necessary and sufficient that one can label its roots by elements of $\F_q$ in such a way that its Galois group is a subgroup of $\Sigma(q)$. More precisely he states the result as follows: 
\begin{quote} {\it ``This remark would have little importance if I had not managed to demonstrate that, conversely, a primitive equation cannot be solved by radicals unless it meets the conditions that I have just stated. (I exclude equations of the ninth and twenty-fifth degree.)"}
\end{quote}
In order to get a flavor of this statement, let us look at the simplest case, which is an equation of the fourth degree.  Now $4= 2^2$ is a prime power and hence we can consider the  field  $\mathbb{F}_4$ which is obtained  by adjoining to the field $\mathbb{F}_2$ of two elements the cube root of unity $j$, a  solution of the equation $1+j+j^2=0$.  One can check  that the group $\Sigma (4) $ is identical to the group $S_4$ of permutations of four elements. It will follow that the group $S_4$ has a peculiar property not shared by any other  symmetric group. Its alternating subgroup $A_4$ is not a simple group. Let us look at this latter group $A_4.$ It contains as a normal subgroup a subgroup of order 4 which is not cyclic and which one can describe as the additive group of the two-dimensional vector space $\mathbb{F}_2^2.$ The affine group of $\F_4$ is $A_4$ and is the semi-direct product of  the above additive group  by the multiplicative group of $\F_4$ which is a cyclic group of order 3.  The Frobenius automorphism  
of $\F_4$ acts non-trivially on $A_4$ and the group $S_4$ is the semi-direct product of $A_4$ by the action of the Frobenius. 

\medskip 
As it turned out,  even in the case of the square $q=p^2$ of a prime it is not true that the condition stated by Galois is necessary for a primitive equation to be solvable, if one takes for  ``primitive'' the definition of Peter M. Neumann.  In fact for any prime $p\geq 7$ the group which is the square of the affine group of $\F_p$ to which one adjoins the interchange of the two copies of $\F_p$ in the two-dimensional vector space over $\F_p$ turns out to be primitive in Neumann's sense, is solvable by construction, but not of the form prescribed by Galois. 

\begin{figure}[H]   \begin{center}
\includegraphics[scale=0.6]{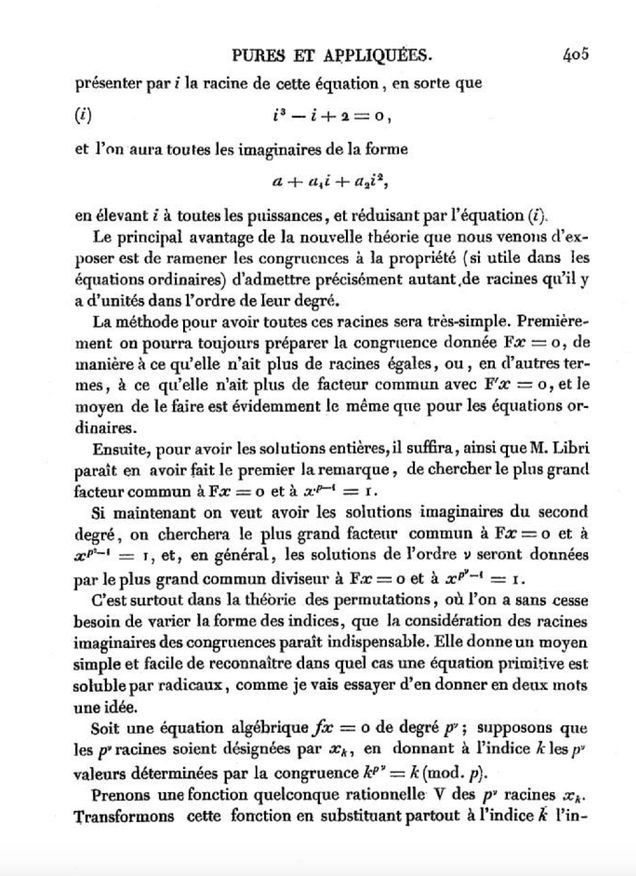}
\end{center}
\caption{\'Evariste Galois's paper  on finite fields ``\emph{Sur la th\'eorie des nombres}'' was first published in 1830 in the \emph{Bulletin des sciences math\'ematiques, physiques et chimiques}, and was later republished posthumously by Joseph Liouville in 1846 in his \emph{Journal de math\'ematiques pures et appliqu\'ees}.
\label{bulletin1} }
\end{figure}

%\begin{figure}[H]   \begin{center}
%\includegraphics[scale=0.6]{corpsfinisG.png}
%\end{center}
%\caption{Galois.\label{desargues} }
%\end{figure}

 \begin{figure}[H]   \begin{center}
\includegraphics[scale=0.6]{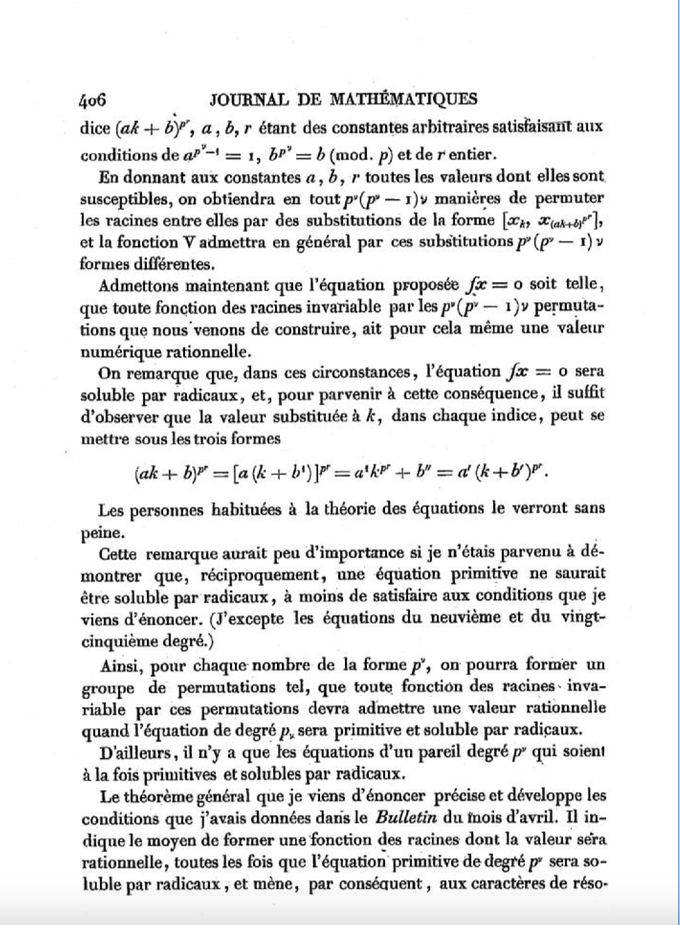}
\end{center}
\caption{Another page from Galois's paper on finite fields. \label{bulletin2} }
\end{figure}
In fact in his last letter Galois writes:
\begin{quote}
{\it ``As a lemma to the theory of primitive equations solvable by radicals, I published in June 1830, in the Bulletin de Ferussac, an analysis of the imaginary numbers in the theory of numbers.

One will find enclosed a proof of the following theorems:
1. For a primitive equation to be solvable by radicals it should be of degree $p^\nu, p$ being prime.
2. All the permutations of such an equation are of the form
$$
x_{k, l, m, \ldots} \mid x_{a k+b l+c m+\ldots+h, a^{\prime} k+b^{\prime} l+c^{\prime} m+\ldots+h^{\prime}, a^{\prime \prime} k+\ldots, \ldots},
$$
$k, l, m, \ldots$ being $\nu$ indices, which, each taking $p$ values, denote all the roots. The indices are taken modulo $p$; that is to say, the roots will be the same when a multiple of $p$ is added to an index.

The group which we obtain by operating all the substitutions of this linear form contains, in all,
$$
p^\nu\left(p^\nu-1\right)\left(p^\nu-p\right) \cdots\left(p^\nu-p^{\nu-1}\right)
$$
permutations.
It is far from being true that in this generality, the equations which they represent will be solvable by radicals. The condition that I have indicated in the Bulletin de Ferussac for an equation to be solvable by radicals is too restricted; there are few exceptions, but there are some."}
\end{quote}
Thus he shows that the Galois group of such equations is contained in the affine group of a vector space of dimension $\nu$ over $\F_p$.  The condition that the action of the Galois group on the set $\Omega$ of  roots is transitive is equivalent to the irreducibility of the polynomial. A stronger condition is that this action is doubly transitive (\ie that the diagonal action on the ordered pairs of distinct elements of $\Omega$ is transitive),  and this implies that the action is primitive. 
The following result was proved in the paper of Bertram Huppert in 1957 mentioned  at the end of the previous section. 

\medskip 
Let $G \subset S_{q}$ be solvable and doubly transitive. Then $q=p^m$ for some prime $p$. Furthermore, if $q \notin\left\{3^2, 5^2, 7^2, 11^2, 23^2, 3^4\right\}$, then $G$ is conjugate to a subgroup of $\Sigma(q)$.

\medskip 

One may conjecture that Galois was using double transitivity as his definition of primitivity for equations of composite degree since the theorem of Huppert singles out, apart from a few exceptional degrees, the equations  Galois had described in his paper in the Bulletin de Férussac.
In any case this discussion also stresses that Galois theory deals not just with groups but with groups acting on sets, and this fact becomes apparent in Grothendieck's version of the Galois correspondence.

   \section{Liouville} 
    This tragic series of misunderstandings between Galois 
and the mathematicians of his time (except of course for this strong link with
 Abel, almost akin to metempsychosis) 
 wonderfully   came to an end 11 years after his death through
the clairvoyance of Liouville
in 1843.

     \begin{figure}[H]
\begin{center}
\includegraphics[scale=0.9]{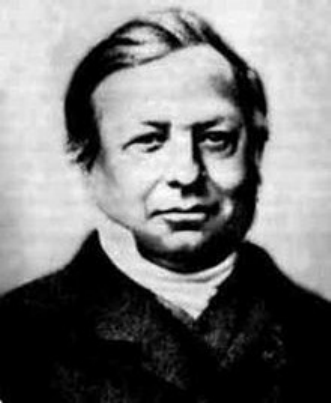}
\end{center}
\caption{Joseph Liouville (1809-1882).\label{liouville} }
\end{figure}
\begin{figure}[H]
\begin{center}
\includegraphics[scale=0.35]{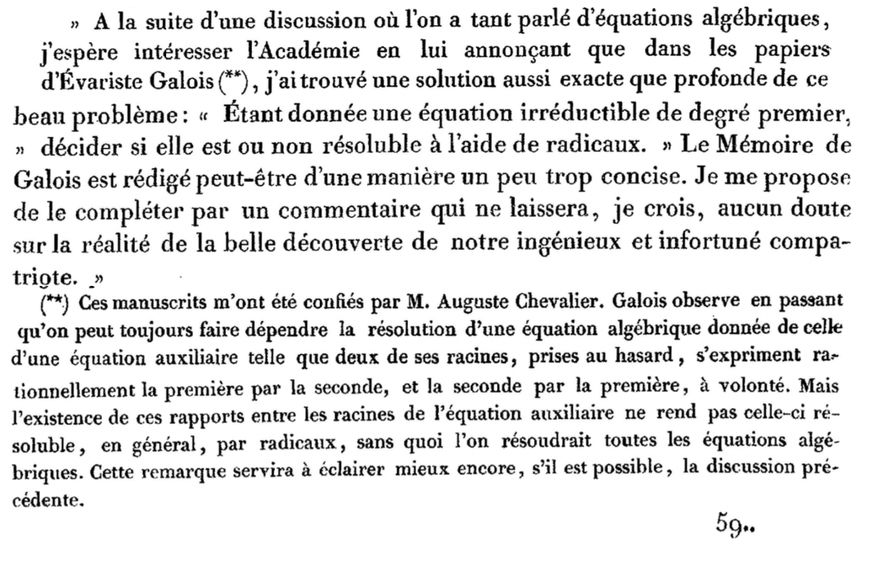}
\end{center}
%\caption{Galois.\label{liouville1} }
\end{figure}

\begin{quote} {\it ``Following a discussion in which so much was said about algebraic equations, I hope to interest the Academy by announcing that in the papers of \'Evariste Galois, I have found a solution as exact as it is profound
to this beautiful problem: `Given an irreducible equation of  prime degree, decide whether or not it is solvable by radicals.' Galois's paper is written perhaps a little too concisely. I propose to complete it with a commentary which will, I believe, leave no doubt as to the reality of the beautiful discovery of our ingenious and unfortunate compatriot."}\newline [Joseph Liouville, presenting Galois's work to the Academy.]
\end{quote}

So 11 years went by  before Liouville, who was two years older than Galois, received the papers,  
recognized their importance,  and told the Academy about it.

% \begin{figure}[H]   \begin{center}
% \includegraphics[scale=0.4]{galois-dieudonne.png}
% \end{center}
%\caption{Galois.\label{desargues} }
% \end{figure}

\section{Modern language: using fields and automorphisms}

\begin{quote}
{\it ``It is certainly unnecessary to reiterate after so many others what mathematics owes to Galois. Everyone knows that his ideas are at the very source of modern Algebra; what is perhaps less known is that he had also, undoubtedly, reached the essence of the theory of abelian integrals, as Riemann would develop it 25 years later."}\\
 ― Jean Dieudonn\'e
\end{quote}
In this section we shall translate into  modern language Galois's Theorem stated above,  which defines the Galois group $G$ 
as the only group of permutations  of the
roots with the  property that 
for any rational fraction $R\in k(x_1,\ldots,x_n)$ one has $R((\alpha_j))\in k$ if and only if $R$ is invariant under $G$, as in \eqref{Galgroupchar}, with $\Q$ replaced by $k$.	
This result is best understood in terms of automorphisms of field extensions. Assuming for simplicity that the base field $k$ is of characteristic zero and letting $K$ be an algebraic closure of $k$, one considers the field $F\subset K$ 
 generated by all roots of the given equation
\eqref{Galbasic}. Then using the auxiliary equation 
\eqref{Galeq2.6} one finds 
that any root $\eta$ of $W(\eta) = 0$ generates
$F$. 
 This shows that, if
we decompose $W$ into irreducible factors over $k$ as in
\eqref{Galdec}, we then have for each factor $W_i$ an isomorphism
\begin{equation}
\label{Galeq2.10} F \simeq k [x] / W_i,  \ \ \ \    \forall  i \, .
\end{equation}
In particular all the $W_i$ have the same degree $d$. Let us then
fix $W_1$ by $W_1(\xi)=0$ and  identify $F$ with $k [\xi] / W_1$.
Since all roots of $W=0$ are rational functions of $\xi$, the
polynomial $W_1$ has all its roots in $F$ and splits over $F$ as a
product of polynomials of degree one. For each  root $\eta$ of $W_1
= 0$ we thus get an automorphism of $F$
\begin{equation}
\label{Galeq2.11} \theta \in {\rm Aut}_k (F)
\end{equation}
uniquely determined by $\theta(\xi)=\eta$.  Their action on the
roots of \eqref{Galbasic} is given exactly by \eqref{Galgroup} and
Galois's characterization of the group $G$ is simply that $G={\rm
Aut}_k (F)$. To be more precise, note that if $\sigma$ is a
permutation of the roots fulfilling \eqref{Galgroupchar}, then the map
$$
Q(\alpha_1,\ldots,\alpha_n) \mapsto
Q(\sigma(\alpha_1),\ldots,\sigma(\alpha_n))
$$
gives a well-defined homomorphism $\rho$ from $F$ to $F$ 
which  is the identity on $k$ so that $\rho\in {\rm
Aut}_k (F)$. This shows that any  permutation of the roots
fulfilling \eqref{Galgroupchar} is induced by an element of ${\rm Aut}_k (F)$.
It remains to show that the group ${\rm Aut}_k (F)$ fulfills
\eqref{Galgroupchar} and any strict subgroup fails.  Given a group
$H$ of automorphisms of a field $F$ one lets $F^H$ be the subfield
$$
F^H\,=\{x\in F\,;\;\theta(x)=x\quad \forall \theta \in H\}\,.
$$
The remaining step is immediate using the following well-known
general result due to Emil  Artin.\footnote{See: {\it Galois Theory} by E. Artin.} 

\medskip 

{\bf Lemma.}\label{Galprop2} {\it Let $F$ be a field of characteristic zero and $H$ a finite group of
automorphisms of $F$.
\begin{enumerate}
\item One has  $[F : F^H] = \# H$.
\item $\Aut_{F^H} \, F = H$.
\end{enumerate}}

\medskip 

\proof   We assume that the fields have characteristic
zero. Let us first show that $[F : F^H]
\leq \# H$. We let $m =\# H$. We take $m+1$ elements $\xi_0 , \ldots
, \xi_m \in F$ and consider the matrix with coefficients in $F$
$$
T = \begin{pmatrix}
\sigma_1 (\xi_0) &\ldots &\sigma_1 (\xi_m)\\
\ldots &\ldots &\ldots\\
\ldots &\ldots &\ldots\\
\sigma_m (\xi_0) &\ldots &\sigma_m (\xi_m)
\end{pmatrix}, \    \   H=\{\sigma_j\mid j=1, \ldots , m\}
$$
which has $m$ rows and $m+1$ columns. Thus it has a non-trivial kernel
and there exists  $$\eta =
\begin{pmatrix} \eta_0 \\ \vdots \\ \eta_m
\end{pmatrix}\in F^{m+1},$$ such that $T \eta = 0$ and $\eta \neq 0$. One has $\eta_j \neq 0$
for some $j$ and we can assume $j=0$ and in fact $\eta_0 = 1$ by
$F$-linearity of the kernel. Then for any $\sigma\in H$, one has  $\sum \sigma (\xi_j) \, \eta_j = 0
\Rightarrow \sum \xi_j \, \sigma^{-1} (\eta_j) = 0$. Averaging over
$H$ gives a non-trivial relation $\xi_0 + \sum \xi_j \, \lambda_j =
0$, with $\lambda_j \in F^H$ showing that $\xi_0$ is in the linear span of the $m$ elements $\xi_j$, $j=1,\ldots ,m$. Thus $[F : F^H] \leq \# H$.

\medskip 

 Let $k = F^H$. To get a bound on $\Aut_k (F)$ one proves a bound
on the cardinality of the set of $k$-linear field morphisms $F
\stackrel{\theta}{\to} K$, where $K$ is an algebraic closure of $k$. We assume for simplicity that 
 $ F=k(\xi)$ where $\xi$ is a primitive element.\footnote{A similar argument works in general.} Then let $P$ be the monic irreducible polynomial with
coefficients in $k$ such that $P(\xi) = 0$ (the minimal polynomial
of $\xi$). Its degree is $[F: k]$. 
We know $\theta$ on $k$, and to define it on $k(\xi)$ requires
choosing a solution of $P(X) = 0$ in $K$ and there are
$\deg P = [F : k]$ such solutions. Thus,  one gets the
bound
\begin{equation}
\label{Galeq2.12} {\rm Card}({\rm Hom}_k (F,K)) \leq  [F:k] .
\end{equation}
It follows thus that $\# \Aut_k (F) \leq [F:k]$ and (1) and (2)
follow.
\endproof

\medskip 

{\bf Corollary.}
\label{Galcor1}
{\it Let $F$ and $H$ be as above, with $k = F^H$. Then, for $\xi \in F$,
$$
\xi \ \hbox{generates} \ F \ \hbox{over} \ k \Leftrightarrow \theta
(\xi) \ne \xi\quad \forall \, \theta \ne 1 \quad (\theta \in H) \, .
$$}

\medskip 

\proof The implication $\Rightarrow$ is immediate. To get the other,
let $P$ be the minimal polynomial of $\xi$. Then all $\theta (\xi)$
are roots of $P$ and are distinct, so that $\deg (P) \geq m =\# H$.
The subfield $k(\xi)$ has degree $m$ over $k$ and equals $F$.
\endproof

\medskip

{\bf Proposition.}\label{Galprop3}
{\it Let $F$, $H$, and $k = F^H$ be as above. Let $\xi_j \in F$ be such
that 
$$\theta(\xi_j) = \xi_j, \ \forall j,  \Rightarrow \theta = \id\,.$$ 
Then $F$ is the ring generated by the $\xi_j$ over $k$.}	

\medskip

\proof Let $R$ be the ring generated by the $\xi_j$ over $k$. Since we have $R \subset F$,
 every non-zero element $\eta \in R$ is injective as a
multiplier of $R$, hence also surjective on this finite-dimensional
$k$-vector space and hence admits an inverse in $R$. Thus $R$ is a subfield of $F$ and we just need to
show that the subfield generated by the $\xi_j$ is $F$.

\medskip 

Let $k_1 = k(\xi_1)$ and $P_1$ be the corresponding irreducible
polynomial over $k$. It is obtained using the subgroup $H_1 = \{ \theta \in H \, : \
\theta (\xi_1) = \xi_1 \}$, as the product 
\begin{equation}
\label{Galeq2.13} P_1 (X) = \prod_{H/H_1} (X - \theta
(\xi_1))\,.
\end{equation}
Its degree is the cardinality of $H/H_1$, \ie $m/m_1$, using the orders of these groups.
One has $[k_1:k] = \deg P_1 = m/m_1$. Since $[F : F^{H_1}] =
m_1$, one has $[F^{H_1}:k]=m/m_1$, and since $k_1 \subset F^{H_1}$, we get
\begin{equation}
\label{Galeq2.14} k_1 = F^{H_1} \, .
\end{equation}
The relative situation of $k_1\subset F$ is now similar to that of $k\subset F$ and
allows one to proceed using $\xi_2$ and $k_2 = k_1 (\xi_2)$, so that $k_2
= F^{H_2}$ with
\begin{equation}
\label{Galeq2.15} H_2 = \{ \theta \in H_1 \, : \ \theta (\xi_2) =
\xi_2 \} \, .
\end{equation}
In the end we get $H_n = \{ 1 \}$ with $k_n = F = k(\xi_1 , \ldots ,
\xi_n)$ as required.
\endproof

In fact the proof above  yields the
``fundamental theorem" of Galois theory.
Given any subfield $k \subset E \subset F$ with $k=F^H$ as above, one has
\begin{equation}
\label{Galeq2.16} E = F^J \, , \ \ \text{ with } \ \ J = \{ \theta
\in H \, : \ \theta (\xi) = \xi \quad \forall \xi \in E \} \, ,
\end{equation}
and this correspondence is a bijection between subgroups of $H$ and subfields 
$k\subset E\subset F$. Normal subgroups correspond to {\it normal extensions}, and one then obtains the following characterization of normal extensions.

\medskip 

{\bf Proposition.}
\label{Galprop4} {\it Let $k \subset F$ be a finite
extension of fields of characteristic zero. Then the following are equivalent.
\begin{enumerate}
\item $k = F^G$ where $G = \Aut_k (F)$.
\item Any irreducible polynomial $P \in k [X]$ with one root in $F$
has all its roots in $F$.
\item There exists $\xi \in F$, with $k(\xi) = F$, such that all roots
of $P(X) = 0$ (minimal polynomial of $\xi$) are in $F$.
\end{enumerate}	}

\medskip

We now exhibit the fact which is the core of the solvability by radicals for equations  with abelian Galois groups, as an instance of the spectral decomposition, to appeal to analysts.  We consider the following situation, familiar to Gauss: one has a field  extension $k\subset F$ and an automorphism $\sigma\in \Aut_k (F)$ such that $k=F^H$ where $H$ is the cyclic group generated by $\sigma$. Let $m$ be the order of $H$. We also assume that $k$ contains a primitive $m$-th root of unity $\zeta$. The spectral decomposition of $\sigma$ is given by the following  $k$-linear projection operators 
$$
\Pi_j:=\frac 1m \sum_{\ell=0}^{m-1} \zeta^{j\ell}\sigma^\ell\,.
$$
The ranges of these projections $\Pi_j$ are one-dimensional $k$-vector spaces, and their elements are characterized as fulfilling the eigenvalue equation 
$$
\eta \in {\rm Range}(\Pi_j)\iff \sigma (\eta)=\zeta^{-j }\eta.
$$
The spectral theorem amounts to the identity 
$$
\id=\sum \Pi_j.
$$
    One gets that, provided $\zeta^j$ is a primitive $m$-th root of $1$, any non-zero element $\eta\in {\rm Range}(\Pi_j)$ generates the extension $F$ over $k$ while its $m$-th power $\eta^m\in k$, thus providing a solution by radicals of any equation whose splitting field is $F$.
   
   \medskip
   
    It is worthwhile for the reader to consider the following issue.     A subtle but essential point concerns the precise meaning of \emph{solvability by radicals}.  
In the algebraic sense, a polynomial \(f(x) \in k[x]\) is said to be \emph{solvable by radicals over \(k\)} if its splitting field is contained in a field obtained from \(k\) by successively adjoining elements 
\(r_1, r_2, \dots, r_m\) satisfying relations
\[
  r_i^{\,n_i} \in k(r_1, \dots, r_{i-1}),
\]
where each \(n_i \ge 2\), and---\emph{crucially}---the \(n_i\)-th roots of unity are already contained in the previous field
\(k(r_1, \dots, r_{i-1})\) (a stricter form of the usual definition, which gives the same solvable equations by the result of Gauss discussed below).  
One is not permitted to introduce \(n_i\)-radicals unless the corresponding \(n_i\)-th roots of unity are available.

\medskip 

This requirement explains why, in the proof that a polynomial with cyclic Galois group is solvable by radicals, we must first assume that the ground field already contains the necessary roots of unity.  
In particular showing that the $n$-th roots of unity, \ie the solutions of the equation
\begin{equation}
\label{RootOne}
x^{n} - 1 = 0\,,
\end{equation} can be expressed by radicals in the strict sense explained above implies that they can be expressed using only radicals of order $<n$ and is an independent and non-trivial step, achieved by Gauss  and preceding Galois theory.  
In fact,  Gauss in his {\it Disquisitiones Arithmeticae}, article 360, shows that for any $n$ the $n$-th roots of unity can be obtained using only radicals of order $<n$ and that equation \eqref{RootOne} is solvable by radicals in the strict sense explained above.   In fact  a look at the standard evaluation of $\zeta_n$ for small values 
of $n$,  say $n=5$, namely 
\[\zeta_5
=
\frac{1}{2}\left(
\frac{\sqrt{5}-1}{2}
+
i\sqrt{\frac{5+\sqrt{5}}{2}}
\right)
\]
should convince us  that the  solvability of \eqref{RootOne} for general $n$ in the strict sense explained above is a non-trivial matter. During the 18th century, mathematicians such as Euler, Vandermonde, and Lagrange struggled to prove  the  solvability of $x^n - 1 = 0$ in terms of lower radicals for general $n$.  
For  $n<11$ one is reduced to equations of degree $\leq 3$, so the result is not surprising. The first interesting case is that of primitive 11th roots of unity, where the auxiliary equation is of degree $5$ and is thus not a priori easy to solve by radicals; it was first solved by Vandermonde in his memoir of 1771. We shall follow the method described by Gauss in article 360 of the {\it Disquisitiones}, but we shall use modern terminology such as Galois group and Fourier transform to make the underlying concepts more transparent. The Theorem below would be an exercise for Gauss.

\medskip 
 The cyclotomic polynomial in that case, since $11$ is prime, is 
$
\sum _{k=0}^{10} z^k
$
and is palindromic by construction so that with $x=z+\frac 1 z$ we get the degree $5$ polynomial whose roots are the $2 \cos(2n\pi/11)$,
\begin{equation}\label{polfive}
Q(x)=x^5+x^4-4 x^3-3 x^2+3 x+1\,.	
\end{equation}

\begin{center}
\begin{figure}[H]
\begin{centering}
\includegraphics[scale=0.7]{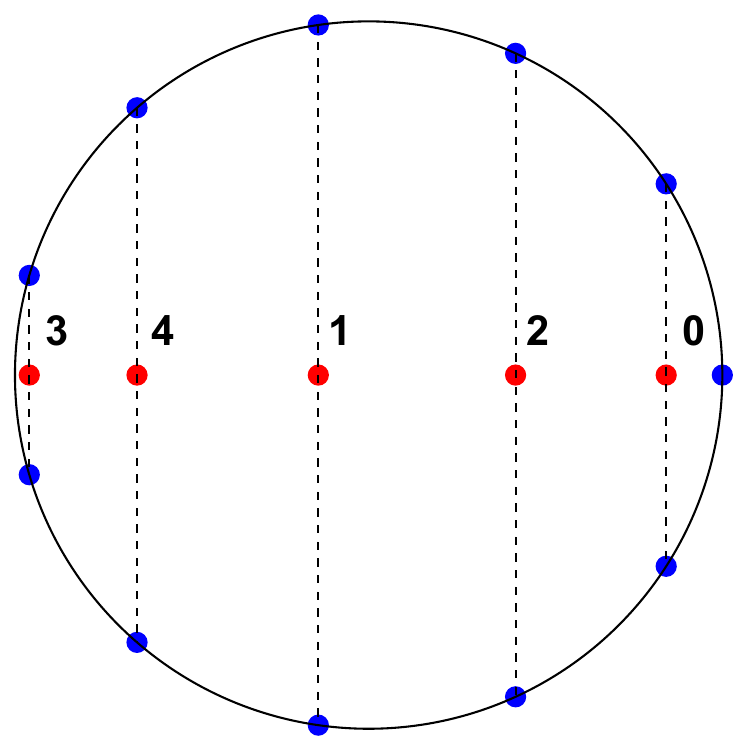}
\caption{The five roots of $Q$ labeled by $\mathbb F_5$;  the Galois group acts by translation of the labels.\label{galoispic11}}
\end{centering}
\end{figure}
\end{center}

{\bf Theorem.}\label{root11} {\it Let $K=\mathbb Q[\,\zeta_5]$ be the cyclotomic field  generated by $\zeta_5=e^{2\pi i/5}$, a primitive fifth root of $1$. Let $P\in K[X]$ be the polynomial $P(X)=-1+\,\zeta_5^4 X+\frac{1}{11}c X^2+
	\frac{1}{11^2}d X^3+\frac{1}{11^3}e X^4$ where 
	$$
	c=2 \,\zeta _5^3+\,\zeta _5^2+4 \,\zeta _5+2, \ \ d=3 \,\zeta _5^3-3 \,\zeta _5^2+9 \,\zeta _5+7, \ \ e=20 \,\zeta _5^3+35 \,\zeta _5^2-6 \,\zeta _5+10\,.
	$$
	Let $\alpha=11\,\beta\in K$, where 
	\begin{equation}\label{beta}
	\beta=-15 \,\zeta _5^3-35 \,\zeta _5^2-25 \,\zeta _5-41\,.
	\end{equation}
	$(i)$~The polynomial $\frac 15\, P$ gives a bijection of the $5$ fifth roots of $\alpha$ to the five non-trivial values of $2\cos(2\pi n/11)$ for $n\in \mathbb Z$.\newline
	$(ii)$~The modulus of the $5$ fifth roots of $\alpha$ is $\sqrt{11}$, and their arguments are the five values modulo $2\pi$,  $$\frac 15\tan ^{-1}\left(\frac{5}{109} \sqrt{1958 \sqrt{5}+4385}\right)+(2k+1)\frac\pi 5\,.$$}

\proof   By construction  the five roots of the  equation $Q(x)=0$ are rational functions of each other, and the Galois group is abelian and formed of the iterations of the transformation $x\mapsto A(x)=x^3-3x$, which is the transcription of $z\mapsto z^3$ as $z+z^{-1}\mapsto z^3+z^{-3}$. After reduction modulo $Q(x)$ the iterates of $A$ give 
$$
\left\{x,x^3-3 x,x^2-2,-x^4-x^3+3 x^2+2 x-1,x^4-4 x^2+2\right\}.
$$

\begin{center}
\begin{figure}[H]
\begin{centering}
\includegraphics[scale=0.8]{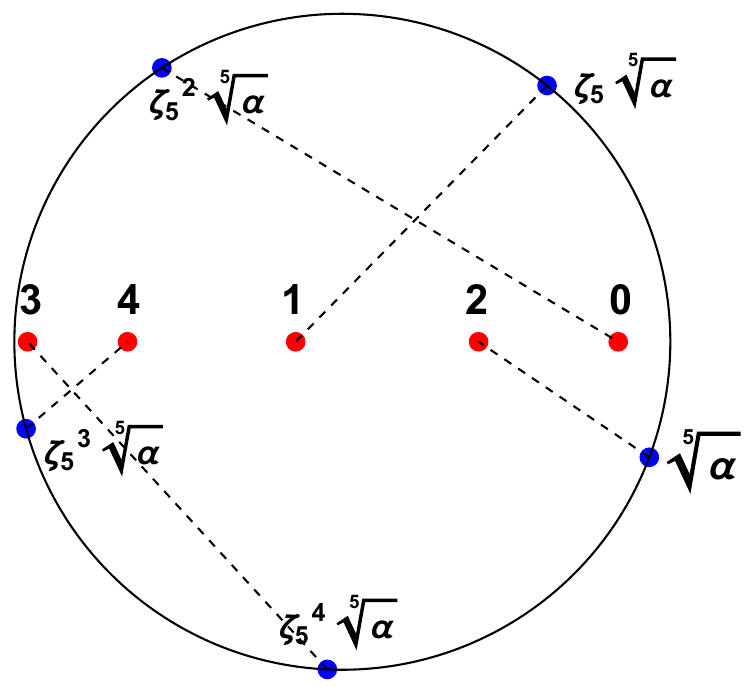}
\caption{The polynomial $\frac15 P$ mapping the five  fifth roots of $\alpha$ to the $5$ roots of $Q$. We have rescaled the roots of $\alpha$ to the unit circle. The multiplication by $\zeta_5$ is transformed into  the translation by $-1\in \mathbb F_5$.\label{galoispicb11}}
\end{centering}
\end{figure}
\end{center}

The element $\alpha\in K$ is obtained by computing the fifth power of the Lagrange resolvent 
\begin{equation}\label{lk}
L=x+\zeta_5\,A(x)+\zeta_5^2\,A^{\circ 2}(x)+\zeta_5^3\,A^{\circ 3}(x)+\zeta_5^4\,A^{\circ 4}(x)
\end{equation}
while working in the quotient $K[x]/Q(x)$, of the ring of polynomials with coefficients in $K$ by the multiples of $Q(x)$. 
By construction,  $L$ is an eigenvector for the Galois action;  one has $\sigma(L)=\zeta_5^{-1}L$, where $\sigma$ is the automorphism of $K[x]/Q(x)$ sending $x$ to $A(x)$, and thus $L^5$ is fixed by the Galois action and  belongs to $K$. The computation gives $L^5=11 \beta=\alpha$, with $\beta$ given by \eqref{beta}. The classical way, due to Lagrange, to recover the terms in the sum \eqref{lk} defining $L$ is, in modern terms, to use the inverse Fourier transform, which requires  knowing  the $L(k)$ obtained by replacing $\zeta_5^m$ by $\zeta_5^{km}$ in the formula for $L$. The inverse Fourier transform introduces a factor $\frac 15$. Each of the $L(k)$ has its fifth power in $K$ and thus one obtains $x$ as a sum of fifth roots of elements of $K$. However, the remaining ambiguity in the choice of these roots is annoying and instead, following Gauss, it is better to only use $L$ and its powers $L^k$. Indeed both $L(k)$ and $L^k$ are eigenvectors for the Galois action of $A$ for the same eigenvalue and thus there exist elements $c(k)\in K$ such that $L(k)=c(k)L^k$ for all $k$. Using this, one obtains a formula for the $A^{\circ j}(x)$ as polynomials with coefficients in $K$ evaluated on $L$. As an example, the polynomial $\frac 15\,P(L)$  in the above Theorem  gives $A(x)$.\footnote{We urge the reader to compute the polynomial giving $x$.} When one replaces $L$ by all the fifth roots $\omega$ of $\alpha$, the  $\frac 15\,P(\omega)$ thus give all the roots of $Q$. Figure \ref{galoispicb11} shows the correspondence $x\mapsto \frac 15\,P(x)$ between the fifth roots of $\alpha$, normalized to the unit circle by rescaling by $11^{-1/2}$, and the roots of $Q$. One checks that multiplication by $\zeta_5$ is transformed into the translation by $-1\in \mathbb F_5$.
\endproof

       \section{Still alive}

Galois published  five articles  in his lifetime. Two appeared in Gergonne’s {\it Annales de math\'ematiques pures et appliqu\'ees} and three in the {\it Bulletin des sciences math\'ematiques, physiques et chimiques}. We discussed one of them,  on the theory of finite fields, in a previous section. 
No discussion of Galois's work  would be  complete without  a reference to his last letter and  his everlasting influence on the development of modern mathematics. On the eve of his fatal duel Galois wrote a letter of about 8 pages to his friend Auguste Chevalier.   Hermann Weyl, in his book {\it Symmetry},  has this to say about this letter:
  \begin{quotation}

\noindent {\it  ``This letter, if judged by the novelty and profundity of ideas it contains, is perhaps
  the most substantial piece of writing in the whole literature of mankind.''}
  \end{quotation}
 
 Galois's  letter ends with the following words:
 \begin{quotation} 
  \noindent {\it  ``I have often dared in my life to advance propositions about which I was not sure,
but all that I have written down has been in my head for nearly a year, and it
is too much in my interest not to be mistaken for anyone to suspect me
of having announced theorems of which I would not have a complete proof.
You will ask Jacobi or Gauss publicly to give their opinion, not on
the truth but on the importance of these theorems.
After this, I hope there will be people who will profit by deciphering all this mess.
I embrace you effusively.\\
E. Galois\\
29 May 1832."}
\end{quotation}
 
 In  this letter, his scientific testament,  Galois goes far beyond the original application of his theory to the solvability of algebraic equations by radicals, and   casts  his theory as a {\it theory of ambiguity.}
 
%  \begin{figure}[H]   \begin{center}
% \includegraphics[scale=0.4]{lettre-galois.png}
% \end{center}
% \caption{Galois.\label{lettreG} }
% \end{figure}

 \medskip 
 In the next sections we shall look at some of the modern ramifications  and extensions of Galois theory and its impact on modern mathematics.

\section{Parametrized  ambiguity}

\begin{quotation}    
\noindent {\it ``You know, my dear Auguste, that these subjects are not the only ones I have explored. My reflections, for some time, have been directed principally to the application of the theory of ambiguity to transcendental analysis. The aim was to see a priori  in a relation among quantities or transcendental functions, what transformations one may make, what quantities one may substitute for the given quantities, without the relation ceasing to be valid. This enables us to recognize at once the impossibility of many expressions which we might seek. But I have no time, and my ideas are not yet well developed in this field, which is immense."\endnote{Original French:   ``Tu sais, mon cher Auguste, que ces sujets ne sont pas les seuls que j’aie explorés. Mes principales méditations depuis quelque temps étaient dirigées sur l’application à l’analyse transcendante de la théorie de l’ambiguïté. Il s’agissait de voir a priori dans une relation entre des quantités ou fonctions transcendantes quels échanges on pouvait faire, quelles quantités on pouvait substituer aux quantités données sans que la relation pût cesser d’avoir lieu. Cela fait reconnaître de suite l’impossibilité de beaucoup d’expressions que l’on pourrait chercher. Mais je n’ai pas le temps et mes idées ne sont pas encore bien développées sur ce terrain qui est immense."}}\\
 ― \'Evariste  Galois,  la lettre testament,   May 29, 1832
\end{quotation}

In his  amazing  testament letter to his friend Auguste Chevalier, written on the eve of his fatal duel, Évariste Galois reflects on various topics, including the applications of  {\it ambiguity}  to the theory of transcendental functions.
 Instead of trying to define it precisely and   restricting its meaning,    we shall try to give 
a few examples of how this idea of ambiguity emerges naturally in different contexts in mathematics and why it is important. For example,  we know that the correct way to understand  an elliptic integral 
$$\int \frac{dx}{\sqrt{P(x)}},$$
  where $P$ is a polynomial of degree 3 or 4 with distinct roots,  is to extend the domain of $x$ to the complex plane and  invert  the  {\it ambiguously}  defined  {\it multivalued function}  to  obtain a single-valued function, called an  elliptic function,  which is   a {\it doubly periodic function}. Euler and Legendre, following the original work of Fagnano in the early 18th century,     tried hard in many pages to understand the nature of  the addition theorems of elliptic integrals and tried, without any success, to extend them to more general hyperelliptic integrals. At long last it turned out that the crucial step was to move over to the complex plane from the real line,  and to invert the elliptic integral to get a well-behaved meromorphic function.  

\medskip 

This was first understood by Gauss,  who explicitly mentioned his inversion of the lemniscatic integral   $\int \frac{dx}{\sqrt{1-x^4}},$    in several places in his diary starting from January 1797,  but  did not publish his results, and then by Abel and Jacobi in the 1820s. The idea of inverting an ill-defined multivalued function to obtain a single-valued function became  a theme  in the work of Abel and Jacobi. When $P(x)$ is a polynomial of degree bigger than 4, inverting such multivalued functions is far more delicate.  For example the domain of this inverse function is not to be found in the complex plane, but in $\mathbb{C}^g$, where Jacobi inverted $g$ such integrals at once, $g$ being the genus of the algebraic curve $y^2= P(x)$, and the inverse function, now called an {\it abelian function},  turns out to be periodic with $2g$ periods. 
 
\medskip

Abel, without having the geometric perspective of Riemann surfaces, which were introduced later by Riemann,  understood many aspects of this theory of abelian functions in his own way along  algebraic lines  and that is why they are named after him.   A full theory of abelian functions  and abelian varieties  had to wait for Riemann to appear on the scene some 30 years later.\footnote{Bernhard Riemann, {\it Theorie der Abel'schen Functionen}, Crelle Journal, 1857.} As for Galois, we have no doubt that he  had started thinking about this question of abelian functions and that is what he refers to as transcendental functions in the above quotation.  How much he understood we shall never know, but at least one person had the necessary insight to make an educated guess:

\begin{quotation}
\noindent {\it ``The founder of the theory of algebraic functions of one variable would undoubtedly have been Galois had he lived; this is suggested by the indications found on this subject in his famous testament letter, written on the eve of his death, from which one can conclude that he was already touching upon some of Riemann's main discoveries. Perhaps he would have given this theory an algebraic aspect, in line with the spirit of the contemporary works of Abel and his own research in pure algebra. On the contrary, Riemann, one of the least algebraic among the great mathematicians of the 19th century, placed the theory under the sign of the  `transcendental' (a term which, for the mathematician, is opposed to `algebraic' and designates everything that belongs properly to the continuous)." } \\
--- Andr\'e Weil, {\it De la m\'etaphysique aux math\'ematiques}. 

\end{quotation}

\subsection*{Covering spaces from elliptic integrals}
Before dealing with the general case of the ambiguity associated to multivalued functions, let us deal in more detail  with the above case of elliptic integrals. 
Consider the elliptic integral 
$$F(z) = \int_{z_0}^z \frac{dx}{\sqrt{P(x)}}$$
where $P(x) = (x-e_1)(x-e_2)(x-e_3)$ is a cubic polynomial with distinct roots.

The geometric picture underlying this multivalued  function $F(z)$ is the following:

\begin{enumerate}
\item \textbf{The elliptic curve:} Consider the Riemann surface $E$ defined by 
$$y^2 = P(x)\,.$$
This is a compact Riemann surface of genus 1, obtained by gluing two copies of $\mathbb{C} \cup \{\infty\}$ along the branch cuts of $\sqrt{P(x)}$.

\item \textbf{The holomorphic differential:} The form $\omega = \frac{dx}{y}$ is a holomorphic differential on $E$ (nowhere vanishing). Integration gives a map
$$\Phi: \widetilde{E} \to \mathbb{C}, \quad p \mapsto \int_{p_0}^p \omega$$
where $\widetilde{E}$ is the universal cover of $E$.

\item \textbf{The period lattice:} The integral is multivalued due to the periods. If $\gamma_1, \gamma_2$ are generators of $H_1(E, \mathbb{Z}) \cong \mathbb{Z}^2$, then
$$\Lambda = \left\{ n_1 \omega_1 + n_2 \omega_2 : n_1, n_2 \in \mathbb{Z} \right\}$$
forms a lattice in $\mathbb{C}$, where $\omega_j = \oint_{\gamma_j} \omega$.

\item \textbf{The covering structure:} We get a tower of coverings:
$$\mathbb{C} \xrightarrow{\pi_1} \mathbb{C}/\Lambda \xrightarrow{\pi_2} \mathbb{P}^1\,.$$

\begin{itemize}
\item $\mathbb{C} \to \mathbb{C}/\Lambda$: Universal covering of the torus
\item $\mathbb{C}/\Lambda \cong E$: The elliptic curve as a complex torus
\item $E \to \mathbb{P}^1$: The projection $(x,y) \mapsto x$ (2-to-1 branched covering)
\end{itemize}

\item \textbf{The involution:} The map $\iota:(x,y) \mapsto (x,-y)$ on $E$ corresponds to $z \mapsto -z$ on $\mathbb{C}/\Lambda$ (taking the base point $p_0$ at infinity, which $\iota$ fixes). The quotient $E/\langle \iota \rangle \cong \mathbb{P}^1$ gives the $x$-coordinate.
\end{enumerate}

\textbf{Monodromy interpretation:}

\begin{itemize}
\item Loops in $\mathbb{P}^1 \setminus \{e_1, e_2, e_3, \infty\}$ lift to paths on $E$
\item Going around branch points permutes the two sheets: $y \mapsto -y$
\item Closed loops on $E$ lift to paths in $\mathbb{C}$ differing by periods
\item The fundamental group $\pi_1(E) \cong \Lambda$ acts on $\mathbb{C}$ by translation
\end{itemize}

This exhibits the elliptic integral as naturally living on the universal cover $\mathbb{C}$ of the elliptic curve, with the period lattice $\Lambda$ encoding the monodromy of the multivalued function.

\subsection*{Ambiguity and multivalued functions}

\medskip Let us give a simple framework to formulate the  ambiguity associated to a multivalued function $F$ on a space $B$. In general the ambiguity can be encoded   by  a surjective map
$$\pi: Y \to B,$$
 where $Y$ and $B$ are  sets without any extra structure, and where for each $b\in B$ the possible choices for the value of $F(b)$ form the set $ \pi^{-1}(b)$ which is the fiber over $b$. Turning  $F$ into a well-defined function is achieved by choosing a   section for the map $\pi$, \ie a map $s: B \to Y$ such that $\pi\circ s= \id_B$, that is, for each base point $b \in B,$  $s(b)$  should be in the fiber over $b$, \ie in the set $ \pi^{-1}(b)$. Now,   while axioms of set theory, in particular the axiom of choice, guarantee that such a  section $s$ always exists, there is no {\it canonical choice} for $s$. That is,  there is an ambiguity in  choosing  a section,  unless $\pi$ is injective. The nature of mathematics is such that in many situations if we also insist on choosing our section from a relevant  class of maps, like continuous, algebraic, etc., then in fact no such section exists at all because of this ambiguity of choice!    In general, associated to this ambiguity there is a symmetry group acting on possible choices, \ie on the set of possible sections. In the above example of elliptic integrals the space $B$ is $B=\mathbb{P}^1$, the space $Y=\C$ and the projection $\pi$ is given by $\pi_2\circ \pi_1$. The natural symmetry group is the semi-direct product of the group $\Z^2$, which adds the periods to the value of the function, by the involution which changes the sign of the square root. In the most general situation the  symmetry group is contained in the tautological one 
$$G= \prod G_b\,,$$ which is the Cartesian product of permutation groups of the fibers. This group acts on  the space of sections by 
$(gs)(b) = g(b)s(b)$. Alternatively we can define $G$ as the group of  bijections 
$g: Y \to Y$
 that commute with $\pi$. This group is the largest group of ambiguities of the problem of choosing a  section.   We can reduce this symmetry  at the cost of introducing more structure into the problem and thus restricting the ambiguity. This happens in differential geometry or gauge theory of particle physics where the group is reduced to the  group of gauge transformations of the second kind. In the extreme case we can break the symmetry group to just the trivial group and then there won't be any ambiguity. For example, if we put a total ordering on $Y$ and assume each fiber is finite, then we can choose $s(b)$ to be the smallest element in the fiber  over $b$ and we  get a canonical section in this way. 

\medskip

 We shall meet, in Chapter \ref{RH}, a really non-trivial example of a multivalued function. It is involved in Riemann's formula for the number $\pi(x)$ of primes less than $x$, and is the function given by the integral logarithm. The fact that it is multivalued plays a key role in the middle term of Riemann's formula which involves the values of this function on powers $x^\rho$ where the $\rho$ are non-trivial zeros of the Riemann zeta function. For now we deal with an extremely simple example to illustrate the general framework and prepare for the analogy with the Galois ambiguity.

\subsection*{The square root}
A simple example of a multivalued function is the square root $\sqrt z$ and we describe in some detail  the associated covering. The base $B$ is the circle $B=S^1=\{z\in \C\mid \vert z\vert=1\}$ and the two values of the square root give another copy of the  circle $Y=S^1$ with 
 the covering map $p: Y \to B$ given by $p(z) = z^2$. Let us try to make a continuous choice of square root $s:B\to Y$, $p\circ s=\id$. Using the symmetry $z\to -z$ we can assume that $s(1)=1$. Let $y=s(-1)$; one has $y^2=-1$ and thus $y=\epsilon  i$ where $\epsilon=\pm 1$. Using the continuity of $s$ one then obtains that the loop $\gamma(t) = e^{2\pi i \epsilon t}\in B$ for $t \in [0,1]$ lifts uniquely as $s(\gamma(t))= e^{\pi i \epsilon t}\in Y$, and while the base path $\gamma$ makes one complete loop: $e^{2\pi i \cdot 0} = 1 \to e^{2\pi i \cdot 1} = 1$, the lifted path $\tilde{\gamma}$ only goes halfway: $e^{\pi i \epsilon\cdot 0} = 1 \to e^{\pi i\epsilon \cdot 1} = -1$, which contradicts the equality $s(1)=1$. 
  So there is no continuous section to the original map. Using this fact, our readers can enjoy showing that the solution to 
a   quadratic equation 
$$ax^2 +bx +c=0$$
cannot be a rational function in $a, b, c$. That is, {\it a priori} and by a topological argument, we  can infer that any such solution must be more complicated than  just a rational function. Ambiguity implies complexity!

\medskip

\subsection*{Galois theory and covering spaces}
One of course naturally wonders if this simple observation, relating the theory of equations and fundamental groups, can be pushed further. The starting point here  is a remarkable similarity between Galois theory of field extensions and the theory of covering spaces  and fundamental groups in topology. Let us first recall  the Galois correspondence which we saw earlier in this chapter, in its original form.  Let $ k\subset F$  be a finite field extension with Galois group $G = {\rm Aut}_k(F)$. That is, $G$, by definition,  is the group of automorphisms of $F$ that fix $k$ pointwise. The {\it Galois extensions}, by definition,   are the most symmetric extensions in the sense that  the group $G$ is the biggest possible, \ie its order is equal to the degree of the extension.  Now  $G$ acts on the set of roots in $F$ of any  polynomial over $k$ that splits in $F$.   Assuming the extension is Galois, the fundamental theorem of Galois theory defines  a one-to-one correspondence  between subgroups  $H$  of $ G$ and the intermediate extensions  $k\subset E \subset F$. In this correspondence, $E$ appears as the set of fixed  points of $H$, while $H$ is the group of automorphisms of $F$ 
that fixes  $E$ pointwise.  Moreover $H$ is normal in $G$ if and only if $k\subset E$  is a Galois extension, and in that case the quotient group $G/H$ is isomorphic to the Galois group of the extension  $k\subset E$. 

\medskip 
This finitary Galois correspondence can be extended to an infinite Galois theory as follows. Let $k_s$ denote the separable closure of $k$.\endnote{   
Let \( F \) be a field. The {\it algebraic closure} of \( F \), denoted \( \overline{F} \), is the smallest field extension of \( F \) that is algebraically closed. A field \( F \) is said to be \textit{algebraically closed} if every non-constant polynomial in \( F[x] \) has all its roots   in \( F \). Thus, the algebraic closure of \( F \) contains all the roots of every polynomial with coefficients in \( F \), and any element of \( \overline{F} \) is algebraic over \( F \), meaning it is a root of some non-zero polynomial in \( F[x] \).
 The {\it separable closure} of \( F \), denoted \( F_{s} \), is the largest separable extension of \( F \) inside the algebraic closure \( \overline{F} \). A field extension \( E \) of \( F \) is called \textit{separable} if every element of \( E \) is separable over \( F \), meaning that it is a root of a polynomial in \( F[x] \) with simple roots. 
Thus, the separable closure of \( F \) consists of all elements of \( \overline{F} \) that are separable over \( F \). If $F$ has characteristic zero, 
$F_s$ is just the algebraic closure of $F$.} The {\it absolute Galois group} of $k$ is the  group 
$ G= {\rm Gal}(k_s/k)$. Under its profinite topology, $G$  is a compact Hausdorff topological group. This topology was introduced by Krull in 1928,   since, starting with Dedekind in 1901, people had realized that  the infinite Galois correspondence could possibly work only if we  topologize the absolute Galois group somehow and consider only its continuous actions.\endnote{R. Dedekind, ``\"Uber die Permutationen des K\"orpers aller algebraischen Zahlen,"  (1901).} Now the Galois correspondence takes the form of an equivalence of two categories. Let $\text{FinSet}^G$ denote the category of finite sets equipped with a continuous action of $G$.  It is important not only to deal with  separable field extensions $k\subset  K$,  but also to consider more generally finite-dimensional commutative separable\endnote{A $k$-algebra $A$ is separable if $\bar{A}=A \otimes_k \bar k$ has zero Jacobson radical, where $\bar k$ is an algebraic closure of $k$, that is, if the maximal ideals of $\bar{A}$ have intersection zero.} $k$-algebras.  These finite-dimensional $k$-algebras are isomorphic to a finite product of separable field extensions of $k$.  Grothendieck's formulation of Galois theory is 
 an equivalence of categories
\begin{equation}\label{gal1}
\left(\operatorname{SepAlg}_k\right)^{\mathrm{op}} \simeq \text{FinSet}^G
\end{equation}
between the dual of the category of separable $k$-algebras over $k$ and the category of continuous actions on finite sets of the profinite Galois group $G$.

\medskip
The topological  analogue    of the above Galois correspondence  \eqref{gal1} is the fundamental theorem of covering space theory  which  we recall now. Let $X$ be a connected and  ``nice'' topological space, \ie $X$ is locally path connected and semi-locally simply connected, meaning that loops in small neighborhoods can be contracted in the whole space. Most spaces one deals with in analysis and geometry, but not in algebra or number theory, fall in this category. Let $\Pi_1(X)$ denote the {\it fundamental groupoid}  of $X$. Its objects are the points of $X$ and its morphisms are homotopy classes (with fixed-endpoint homotopies) of  continuous paths between points. Let $\text{Cov}(X)$ denote the category of  covering spaces of $X$. To be precise, we give the definition of  a covering as follows:\newline

A {\it covering space} (or {\it covering map}) is a continuous map $p: Y \to X$ such that for each point $x \in X$, there exists an open neighborhood $U$ of $x$ such that:
\begin{itemize}
\item $p^{-1}(U) = \coprod_{i \in I} V_i$ (disjoint union)
\item Each $V_i$ is open in $Y$
\item $p|_{V_i}: V_i \to U$ is a homeomorphism for each $i \in I$
\end{itemize}
Such a neighborhood $U$ is called an {\it evenly covered neighborhood}.

\medskip 

We shall now describe, for $X$ connected, locally path connected and semi-locally simply connected, the analogy with Galois theory formulated in the following table:

\medskip 

\begin{tabular}{@{}l l@{}}
\textbf{Topology} & \textbf{Algebra} \\

Finite coverings of $X$ & Finite separable algebras over $k$ \\

Connected coverings & Separable field extensions \\

$\pi_1(X, x_0)$ & $\mathrm{Gal}(k_s/k)$ \\

Universal cover & Separable closure \\

Galois covers (regular covers) & Galois extensions \\

\end{tabular}

\medskip

Let  $\text{Set}^{\Pi_1(X)}$  denote the category   of representations of the groupoid $\Pi_1(X)$, \ie of functors from  $\Pi_1(X)$ to sets. Then we have an equivalence of categories
$$ \text{Cov}(X) \simeq  \text{Set}^{\Pi_1(X)}.$$
Let us explain the functors involved in this equivalence. Given a covering $Y \to X$  we obtain a representation of $\Pi_1 (X)$ by  the {\it monodromy
action}  of $\Pi_1(X)$ on fibers.   In the reverse   direction, given a representation $Z$ of the groupoid $\Pi_1(X)$, that is, a set $Z(x)$ for each point $x$ and a bijection $Z(\gamma):Z(x)\to Z(x')$ for each class of paths $\gamma$ from $x$ to $x'$,  we define 
$$Y =  X \times_{\Pi_1(X)} Z=\{(x,z)\mid x\in X,\ z\in Z(x)\},$$ 
with the evident topology, in which the sets $Z(x)$ vary locally constantly. It is a covering space over $X$  and defines the equivalence in the reverse direction.  We note that under this correspondence, the universal cover $\overline{X}$ based at $x_0$ corresponds to the functor $x\mapsto \Pi_1(X)(x_0,x)$ which assigns to $x$ the set of homotopy classes of paths from $x_0$ to $x$.  We can avoid using groupoids, at the cost of fixing a base point.  If we fix a base point $x_0 \in X$,  we get the fundamental group $\pi_1 (X, x_0)$ of homotopy classes of based loops at $x_0$. As a category with a single object it is equivalent to $\Pi_1(X)$. Then we obtain the {\it fiber  functor}
\begin{equation}  F: \text{Cov}(X) \to \text{Set}^{\pi_1(X, x_0)}  \label{ff}
\end{equation}
which sends a covering map $p: Y \to X$ to its fiber  $p^{-1} (x_0)$ at $x_0$. In this  way  we obtain  an equivalence of categories  between the category
$ \text{Cov}(X)$ and the category of sets with an action of $\pi_1(X, x_0)$ and equivariant maps between them. If we are only interested in isomorphism classes of  {\it connected} covering spaces  of $X$,  we can pass to isomorphism classes and obtain a one-to-one correspondence between 
conjugacy classes of subgroups of $\pi_1 (X, x_0)$ 
and isomorphism classes of connected covering maps $Y \to X$.  In this case normal subgroups  correspond to normal or Galois covers, where, by definition, a connected covering map $Y \to X$ is Galois  if its group of automorphisms acts transitively on the fiber. Now fixing a base point has another advantage in that one can then recover the fundamental group as the group of the automorphisms of the fiber functor to sets $\Phi$, obtained by composing $F$ with the forgetful functor:
 \begin{equation}  \pi_1(X, x_0)  \simeq {\rm Aut}(\Phi),    \label{fiber}
\end{equation}
where by an automorphism  of $\Phi$    we mean a natural  isomorphism  between $\Phi$ and itself in the functor category.  This idea of fiber functors plays  an important role in Grothendieck's reformulation of Galois theory which amounts to absorbing both Galois theory and  covering space theory as instances of Grothendieck's formalism of Galois categories, whose linear counterpart is the Tannakian categories and their Galois groups once a fiber functor is chosen.

\medskip 

Now we cannot hope to recover the full fundamental group of a space as a Galois group by algebraic means,  simply because the  universal covering  map  is not an algebraic  map in general.  A simple example is the exponential map  $\exp: \C \to \C^* $  which gives the universal covering space of the punctured plane and is non-algebraic.  In fact at a deeper level, Jean-Pierre Serre constructed  an example in his 1964 paper “Exemples de variétés projectives conjuguées non homéomorphes”\endnote{This article of Serre is published in C. R. Acad. Sci. Paris (Volume 258, pages 4194–4196).}  of smooth projective algebraic varieties defined over an algebraic number field $K$ such that, when considered over the complex numbers via two different embeddings of $K$ into $\mathbb{C}$, the resulting complex manifolds are not homeomorphic. Specifically, these varieties have non-isomorphic topological fundamental groups. 
This construction illustrates that the topological type of a complex algebraic variety can depend on the choice of embedding of its field of definition into $\mathbb{C}$. It highlights the subtle interplay between arithmetic and topology in algebraic geometry. The best we can hope for is to  cast the finite covering maps in algebraic terms. Let us see how this works. 

\medskip 

Let ${\pi_1^{et}(X, x_0)}$ denote the {\it profinite completion} of the fundamental group of a topological space $X$ satisfying the hypotheses above.  By definition,  it is the projective limit of finite quotients of the fundamental group by its normal subgroups:
$${\pi_1^{et}(X, x_0)} = \varprojlim  \pi_1 (X, x_0)/N.$$
It is  a compact topological group, which we call the {\it \'etale  fundamental group} of the space $X$.   Let 
$\text{FinSet}^{\pi_1^{et}(X, x_0)}$ denote the category of finite sets with a continuous action of ${\pi_1^{et}(X, x_0)}$. Then the fiber  
functor $F$  in \eqref{ff}  defines an  equivalence of categories
$$  \text{FinCov}(X) \to \text{FinSet}^{\pi_1^{et}(X, x_0)},$$
where $\text{FinCov}(X)$ denotes the category of finite coverings of $X$. For example, for the punctured plane we obtain 
$${\pi_1^{et}(\C^*,  1)} =  \widehat{\Z},$$
where $$\widehat{\Z} = \varprojlim \Z/{n\Z} = \prod_p \Z_p$$  is  
the ring of profinite integers, the product of all $p$-adic  integers. In the next section we shall pursue this theme of unifying Galois theory of fields with fundamental groups  much further through Galois theory of schemes  \`{a}  la Grothendieck. 

\medskip 
%Finally,  let us check that we can get this \'etale fundamental group as the Galois group of a field extension. Let us %consider the extensions
%$$ \C(z) \subset \C(z)[w],$$ 
%where $w^n = z$. This extension has the Galois group  $\mu_n$, the group of  $n$th roots of unity,   where  a root $%\xi$ acts by  sending $w$ to $\xi w.$  Now we can take the compositum of all these extensions and obtain a field %extension 
%$$ \C(z) \subset \mathcal{R}.$$
%It can be shown that the Galois group of this extension is isomorphic to $\widehat{\Z}$.  

%Now a natural question is if we can obtain this \'etale  fundamental group as the fundamental group of an affine scheme? The answer is yes, and in 
% the next section we shall see even some more interesting examples and explanations. For now we just restrict ourselves to the case at hand.  We %have to % replace the topological space $C^*$ by its  coordinate ring in algebraic geometry. It is simply the algebra $A= \C[z, z^{-1}]$ of Laurent %polynomials. 
%Now how can we define the fundamental group of a ring? One method is to mimick the  formula ???. 

\medskip 

%The similarity between ?? and ?? is of course quite interesting, but one naturallu wonders if both can be in fact obtained  from one universal Galois %theory? The answer is to some extent yes, and the difficulty is not in the consepts invilved but rather  in the fact that using pure algebra to describe %topological spaces is not oerfect. Now the starting point is two observations. First of all a covering   $Y \to X$ can also described in terms of locally %sheaves over $X$ and the language of sheaf theory is far more flexible to deal with topological spacess that one encounters in number theorya  and %algebraic geometry. 

\medskip

\medskip 

%The {\it fiber functor}  formalism can be applied to cast the Tannaka-Krein duality. This duality, extends to Pontryagin duality of locally compact 
% abelian groups to all compact topological groups with the aim of reconstructing the group from its category of representations. Let $G$ be a %compact topologcal group and let $\mathcal{V}_G$  denote its representation category. Thus the objects of  $\mathcal{V}_G$ are finite dimensional %continuous complex representations of $G$ and its morphisms are equivariant maps betwen representations. This is a prime example of a symmetric %monoidal category  with the tensor product of representations playing the role of the monoidal structure. Let $\mathcal{V}$ denote the category of %finite dimensional complex representations. Define a functor 
%$$ F:  \mathcal{V}_G \to \mathcal{V}$$ 
%that assigns to each representation its underlying vector space. It is an exmaple of a fogetfull functor. It was a deep observation of Grothendieck that, %thanks to Tannaka-Krein duality, the group  $G$ can be recovered as the  group of the functor $F$. 

\medskip 

%One might of course wonder if one can  push this idea  further and  use a topological argument to show that a quintic is not solvable by radicals? In %general we can define a map from the {\it space of roots} to the {\it space of equations}
% $$ (z_1, \dots, z_n) \mapsto (x-z_1)\dots (x-z_n)$$
% There is an  ambiguity involved in ordering the roots of a polynomials in that they don't have a natural order. Any permutation of the roots, will result %in the same equation. This means this  map  has no canonical section. 

\medskip 
%Grothendieck found a nice way to extend this result to infinite field extensions and cast the whole Galois theory in a  categorical language which is %more suitable to compare with covering space theory. 
%Let $k$ be a field.  A finite diensional $k$-algebra is called  \'etale if it  is isomorphic to a finite direct sum of separable extensions of $k$. We have a %category of \'etale $k$-algebras and $k$-algebra homomorphisms. Let Gal (k) denote the absolute Galois group of $k$. It is the Galois group of the %separable algebraic closure $\bar{k}$ of $k$. It is compact, in fact profinite,  Hausdorff topological group. The Grothendieck Galois correspondence %define and anti-equivalence of categories  

 \section{Galois theory for schemes}
 
 The scope of Galois theory as well as its conceptual understanding has been entirely renewed in the hands of Alexandre  Grothendieck. Rather than giving a technical description of this development we shall use it to describe the  analogy between knots and primes advocated for a long time by David Mumford  and Barry Mazur. 
\medskip

 We first need to get acquainted with the geometric objects called {\it schemes}. At a superficial level their theory appears as a simple duality between commutative algebras and their spectra which one views as geometric objects. Indeed in the affine case this duality works perfectly and one might be tempted to dismiss the theory as adding one layer of complication to algebraic manipulations. To get going let us quote Robin Hartshorne:  
 \begin{quote}
{\it ``Of what use is it to know the definition of a scheme if one does not realize that a ring of integers in an algebraic number field, an algebraic curve, and a compact Riemann surface are all examples of a regular scheme of dimension one?"}
\end{quote}
 
Let us recall  (Section \ref{primesncg}) the three languages of the Rosetta Stone.  Then clearly the notion of scheme is the right one to connect them since it puts on the same footing the basic objects of the three languages, which are: 
 \begin{itemize}
 \item The ring $\Z$ of integers or more generally the ring of integers in an algebraic number field.
 \item An algebraic curve over a finite field.
 \item A compact Riemann surface.
 \end{itemize}
 
\medskip
To understand what a scheme is, one needs to grasp the possibility of gluing together the spectra of rings, \ie affine schemes. The point of departure is that the spectrum of a ring is a topological space whose points are the prime ideals of the ring.  Their superiority over maximal ideals is that the inverse image of a prime ideal by a morphism of rings is always a prime ideal, while this fails for maximal ideals. Then, given a commutative ring $A$, there is a beautifully simple definition of a topology on the set ${\rm Spec} \,A$ of prime ideals of $A$. Every ideal $J\subset A$ defines an open subset of ${\rm Spec} \,A$ as the set of prime ideals which do not contain $J$. One then works with this topology and finds that the elementary algebraic operation of localization of rings delivers a natural sheaf of rings $\mathcal O$ on the topological space ${\rm Spec} \,A$. The notion of scheme is then at hand. 
 A scheme is a locally ringed space $\left(X, \mathcal O_X\right)$ in which every point has an open neighborhood $U$ such that the topological space $U$, together with the restricted sheaf $\left.\mathcal O_X\right|_U$, is an affine scheme.\newline
 
\medskip
Thus a scheme $X$ has an underlying topological space and the notions of connectedness, of irreducibility and of dimension are directly obtained from this topological space written as $\operatorname{sp}(X)$, read  `space of $X$'. 
 If $X$ is a topological space, we define the dimension of $X$ (denoted $\operatorname{dim} X$) to be the supremum of all integers $n$ such that there exists a chain $Z_0 \subset Z_1 \subset \cdots \subset Z_n$ of distinct irreducible closed subsets of $X$. The dimension of a scheme $X$, denoted $\operatorname{dim} X$, is its dimension as a topological space, \ie $\operatorname{dim} \operatorname{sp}(X)$. We can now evaluate the dimension of the scheme ${\rm Spec} \,\Z$, the affine scheme, spectrum of the ring of integers. Besides the prime ideals associated to the ordinary prime numbers, one has the ideal $\{0\}\subset \Z$ which is prime since there is no zero divisor in the ring $\Z$. As a topological space ${\rm Spec} \,\Z$ consists of the set $\{2,3,5,\ldots\}\cup\{0\}$ with the topology whose non-empty open sets are associated to finite sets $F$ of primes: to $F$ one associates its 
 complement in $\{2,3,5,\ldots\}$ together with $\{0\}$. In particular all non-empty open sets contain the ``generic point'' $0$ and this point is everywhere dense. We then see that ${\rm Spec} \,\Z$ is of dimension $1$.  Let $A$ be a noetherian local ring with maximal ideal $m$ and residue field $k=A/ m$. Then by definition $A$ is a regular local ring if $\operatorname{dim}_k m /m^2=\operatorname{dim} A$.
 By definition a scheme is regular if all of its local rings are regular local rings. It follows that ${\rm Spec} \,\Z$ is a {\it one-dimensional regular scheme}, and thus falls in the same class as an algebraic curve or a compact Riemann surface in perfect compatibility with the Rosetta Stone.
 
\medskip

The extension by Grothendieck of Galois theory to schemes starts from the analogy between the theory of field extensions and  the theory of coverings in topology. In both situations there is a notion of being ``normal'' and in that case a group of automorphisms which can be computed as a quotient of a universal group. The latter is the absolute Galois group in the case of field extensions while it is the fundamental group of the topological space when dealing with coverings. The key notion then that allows one to develop the theory for schemes is that of a finite \'{e}tale  covering of a scheme which goes as follows: 

\medskip

 A morphism $f: Y \rightarrow X$ of schemes is finite  \'{e}tale\footnote{See {\it Galois theory for schemes} by H. W. Lenstra, for the equivalence with the standard definition of  \'{e}tale  morphisms.} if there exists a covering of $X$ by open affine subsets $U_i={\rm Spec} \, A_i$, such that for each $i$ the open subscheme $f^{-1}\left(U_i\right)$ of $Y$ is affine, and equal to ${\rm Spec} \, B_i$, where $B_i$ is a free separable $A_i$-algebra.\newline

\medskip 

 An algebra extension $A\subset B$ is free and separable when $B$ is finitely generated and free as an $A$-module while the trace map $\phi: B \rightarrow \operatorname{Hom}_A(B, A)$ given  by $(\phi(x))(y)=\operatorname{Tr}(x y)$, for $x, y \in B$, is an isomorphism. The first example to consider is that of a field extension, \ie when $A$ and $B$ are fields.  In that case $B$ is a finite-dimensional vector space over $A$. The criterion on the trace is equivalent to the algebraic notion of separability. The latter is automatic in characteristic zero but in characteristic $p\neq 0$, an irreducible polynomial $P(x)$  over $A$ is 
 separable if and only if there does not exist a polynomial $Q\in A[x]$ such that $P(x)=Q(x^p)$. Thus the trace condition selects the separable extensions and thus, when $A$ is a field, one manipulates the same objects when dealing with field extensions or with  connected finite \'{e}tale covers of ${\rm Spec} \, A$. This shows that Galois theory appears as a special case of the following general geometric result: 

\medskip 
 
{\it Let $X$ be a connected scheme. Then there exists a profinite group $\pi$, uniquely determined up to isomorphism, such that the category  of finite étale coverings of $X$ is equivalent to the category $\pi$-sets of finite sets on which $\pi$ acts continuously.}

\medskip

This group is called the  \'{e}tale  fundamental group of the scheme and denoted $\pi_1^{et}(X)$.  Essentially by definition, 
the  \'{e}tale fundamental group of a field $k$ is the group of $k$-automorphisms of a separable algebraic closure $k_s$ over $k$. Note that the absolutely essential caveat about the choice of base point for the fundamental group carries over on the algebraic side to the issue of the choice of algebraic closure! However, for the analogy between knots and primes we need not worry about this since we shall only be dealing with the abelianization of \'{e}tale fundamental groups. By the abelianization $G^{ab}$ of a group $G$ one means that one divides the group by the normal subgroup generated by commutators, \ie elements of the form $uvu^{-1}v^{-1}$. One thus obtains an abelian group and a morphism $G\to G^{ab}$ so that inner automorphisms of $G$ disappear in the process. This shows that we can use $\pi_1^{et}(X)^{ab}$ without worrying about the choice of a base point. 
 
\medskip

In order to illustrate the power of this generalization of Galois theory we shall now apply it to exhibit the analogy between primes and knots. 

\medskip 
 Let us first explain how one obtains the linking number ${\rm link}(C_1,C_2)$ of two disjoint oriented curves in three-space. The linking number was introduced by Gauss in the form of the linking integral but for our purpose we shall use  the universal abelian cover of the  complement of $C_2$ in the three-sphere $S^3$ obtained by adding a point at infinity to three-space. One then uses the induced homomorphisms of $\pi_1$, and the image in $\Z$ of the canonical generator of $\pi_1(C_1)$.
\begin{equation}\label{linking}
C_1\quad \hookrightarrow \quad S^3\setminus C_2, \quad 
\  \  \pi_1(C_1) \longrightarrow \pi_1\left(S^3\setminus C_2\right)^{a b}\simeq \mathbb{Z}.
\end{equation}
 Since the curve $C_1$ is topologically an oriented circle, its fundamental group $\pi_1(C_1)$ is canonically isomorphic to $\Z$. What matters then is that the abelianized fundamental group of the knot complement $\pi_1\left(S^3\setminus C_2\right)^{a b}$ is canonically isomorphic to $\Z$.
 In this classical situation of ordinary spaces the link comes from the Hurewicz theorem. 
Let $X$ be a path-connected space. The Hurewicz homomorphism induces an isomorphism $\tilde{h}_*: \pi_1(X)^{ab}  \rightarrow H_1(X,\Z)$ between the abelianization of the first homotopy group (the fundamental group) and the first homology group with coefficients in $\Z$. In the situation of the knot complement 	$X=S^3\setminus C_2$, one computes $H_1(X,\Z)$ using Alexander-Pontryagin  duality which gives an isomorphism of $H_1(X,\Z)$ with the Pontryagin dual of $H_1(C_2,U)=U$ where $U=\R/\Z$ is the Pontryagin dual of $\Z$, \ie  the compact group  of complex numbers of modulus $1$. What matters then is that \eqref{linking} gives a morphism of abelian groups from $\Z$ to $\Z$ and hence an integer: the linking number ${\rm link}(C_1,C_2)$.

\medskip

The efficiency of Grothendieck's extension of Galois theory to schemes can be appreciated now: it allows one to transpose the above discussion to pairs of primes. 
\begin{table}[H]
\begin{center}
\caption{Here are a few entries in the analogy:}
\bigskip
\begin{tabular}{| c | c |}%{m{5cm}m{5cm}}
\hline
&\\
Sphere $S^3$ & Scheme ${\rm Spec} \,\Z$ \\ &\\
\hline &\\
$\pi_1(S^3)=\{1\}$ & $\pi_1^{et}({\rm Spec} \,\Z)=\{1\}$  \\
&\\ \hline&\\
$H^3(S^3,\Z)=\Z$ & $H^3({\rm Spec} \,\Z,\mathbf{G}_m)=\Q/\Z$  \\
&\\ \hline &\\
Knot $C$ & Prime $p$  \\
&\\
\hline &\\
Inclusion $C\subset S^3$& $r^*:{\rm Spec} \, \F_p\hookrightarrow {\rm Spec} \, \Z$\\ 
&\\
\hline &\\
Knot complement $X=S^3\setminus C$ & ${\rm Spec} \, \Z\setminus \{p\}$\\ &\\
\hline &\\
 $\pi_1(S^3\setminus C)^{ab}=\Z$ & $\pi_1^{et}({\rm Spec} \, \Z\setminus \{p\})^{ab}=\Z_p^*$\\ &\\
\hline 
&\\
 $\pi_1(C_1)\to \pi_1(S^3\setminus C_2)^{ab}$ & $\pi_1^{et}({\rm Spec} \, \F_p)\to\pi_1^{et}({\rm Spec} \, \Z\setminus \{q\})^{ab}$\\ &\\
\hline 
&\\
Linking number$(C_1,C_2)$ & $p\in \Z_q^*$\\ &\\
\hline 
\end{tabular}

\bigskip
where $r:\Z\to\F_p$ is the reduction modulo $p$ and $r^*$ the map it induces on spectra
\end{center}
\end{table}
 What appears as very mysterious in this table is the equality $H^3({\rm Spec} \,\Z,\mathbf{G}_m)=\Q/\Z$ which seems to assert that ${\rm Spec} \,\Z$ is of dimension three. The key fact which is behind this computation is the exact sequence which governs the notion of Cartier divisor. It involves sheaves for the \'{e}tale topology and the main actor is the representable sheaf $\mathbf{G}_m$. It is the functor  represented by the abelian group scheme $\operatorname{Spec}\left(\Z\left[t, t^{-1}\right]\right)$. Thus in the affine context 
$$
\mathbf{G}_m({\rm Spec}(A))={\rm Hom}(\Z\left[t, t^{-1}\right],A)=A^*,
$$
where $A^*$ denotes the multiplicative group of $A$. Another key actor is the generic point  $j:\eta\to{\rm Spec} \,\Z$ which corresponds at the ring level to the ring homomorphism $\Z\to \Q$ associated to localization at the prime ideal $\{0\}$. The exact sequence of sheaves on $\Spec\,\Z$ that governs Cartier divisors is then of the form
\begin{equation}\label{brauer1}
0 \rightarrow \mathbf{G}_{m, \Spec\,\Z} \rightarrow j_* \mathbf{G}_{m, \eta} \rightarrow \coprod_p \Z\vert p \rightarrow 0,
\end{equation}
where $\Z\vert p$ denotes the constant sheaf $\Z$ placed at the closed point $p$.
The three-dimensionality of the scheme $\Spec\,\Z$ then comes from \'etale cohomology $H^2(\Spec\,\Z,*)$ with coefficients in the three sheaves which appear in the above exact sequence. It reflects the peculiar role of the generic point $\eta$ of $\Spec\,\Z$. This ``point'' appears besides the ordinary primes and corresponds to the prime ideal $\{0\}$. While the ordinary primes define closed points of $\Spec\,\Z$, the generic point is everywhere dense. 

\medskip 
The exact sequence \eqref{brauer1} gives rise to a long exact sequence in cohomology on $X=\Spec\,\Z$,  and the local Brauer theory gives an isomorphism,  the Hasse invariant, which we met already in Chapter \ref{Duality},
$$
 \mathrm{H}^2\left(X, \coprod_p \Z \vert p\right)=\bigoplus_p \Q / \Z
$$
which thus yields a cohomology exact sequence of the form
$$
\begin{gathered}
0 \rightarrow \mathrm{H}^2\left(X, \mathbf{G}_{m, X}\right) \rightarrow \mathrm{H}^2\left(\eta, \mathbf{G}_{m, \eta}\right) \stackrel{r_1}{\rightarrow} \bigoplus_p \Q / \Z \rightarrow \mathrm{H}^3\left(X, \mathbf{G}_{m, X}\right) \rightarrow \mathrm{H}^3\left(\eta, \mathbf{G}_{m, \eta}\right) \rightarrow 0.\end{gathered}
$$
The term $\mathrm{H}^2\left(\eta, \mathbf{G}_{m, \eta}\right)$ corresponds to the Brauer theory of the global field $\Q$ 
which contains a contribution from each place of $\Q$ including a contribution $\frac 12 \in \Q / \Z$ for the quaternions,  and the global reciprocity relation allows one to show that the cokernel of $r_1$ is isomorphic to $\Q / \Z$ and, since $\mathrm{H}^3(\eta,\mathbf{G}_{m,\eta})=0$, this gives $\mathrm{H}^3(\Spec\,\Z,\mathbf{G}_m)=\Q/\Z$.
In fact the Brauer theory of number fields was determined in a fundamental result of Brauer, Hasse, and Noether who showed that every central division algebra over a number field is cyclic.\endnote{See `The Brauer-Hasse-Noether Theorem in Historical Perspective' by Peter Roquette for a very interesting historical account of this discovery.  From the Mathematical Reviews review of D. Fenster and J. Schwermer's article, as quoted by J. Milne: ``The young A. A. Albert was also working on the problem at the same time. He had been in correspondence with Hasse during 1930-1931 and he had come close to resolving the problem. Some of his remarks to Hasse had been helpful in the Brauer-Hasse-Noether solution. Within weeks of that event, Albert found an alternate proof, which utilized a suggestion from Hasse.'' }  The Albert-Brauer-Hasse-Noether theorem, that a central simple algebra over a number field which splits at every completion is a matrix algebra, is of the  same depth as the main theorems of class field theory, to which we now turn.

\section{Class field theory and the adele class space}
The following quote from Claude Chevalley in $1940$  illustrates the meaning of class field theory:
\begin{quote}{\it ``L'objet de la théorie du corps de classes est de montrer comment les extensions abéliennes d'un corps de nombres algébriques $K$ peuvent être déterminées par des éléments tirés de la connaissance de $K$ lui-même; ou, si l'on veut présenter les choses en termes dialectiques, comment un corps possède en soi les éléments de son propre dépassement."}\endnote{English translation:  ``The object of class field theory is to show how abelian extensions of an algebraic number field $K$ can be determined by elements drawn from the knowledge of $K$ itself; or, if one wishes to present things in dialectical terms, how a field possesses within itself the elements of its own surpassing."}
\end{quote}
Indeed one of the great achievements of class field theory is to determine a canonical isomorphism of  the Galois group of the maximal abelian extension of a number field $k$ with the quotient of the group $C_k:=k^\times\backslash GL_1(\A_k)$ of idele 
classes of $k$ by the connected component of the identity (see endnotes to Chapter \ref{Intro}).\endnote{The main theorem of global class field theory gives a canonical isomorphism, the Artin reciprocity, between the quotient of the idele class group by the connected component of the identity and the Galois group of the maximal abelian extension of the number field.}
The group $GL_1(\A_k)$ of ideles depends on the ring $\A_k$ of adeles and it is important to spend some time explaining the relation between the field $k$ and  the ring $\A_k$ of adeles. The latter is a locally compact ring that contains the field $k$ as a subring with two properties: it is both discrete and cocompact. In fact global fields are characterized by the existence of a (non-discrete) locally compact semisimple commutative ring in which they are both discrete and cocompact (Iwasawa). In a  sense this ring  $\A_k$ of adeles plays the role of a partner of $k$ now belonging to analysis. 

\medskip 
We have seen several times that it would be wrong to reduce Galois theory to a discussion of groups and that it matters to deal not just with groups but with group actions.  So it is natural to wonder about natural actions of the group $C_k:=k^\times\backslash GL_1(\A_k)$ of idele classes of $k$.  By construction $GL_1(\A_k)$ acts by multiplication on 
$\A_k$, and thus $C_k$ acts naturally on the quotient $k^\times\backslash \A_k$. This is the adele class space of $k$. It is a noncommutative space since the action of $k^\times$ on $\A_k$ endowed with its Haar measure (for the additive group) turns out to be ergodic, thus preventing one from using naive function theory on the quotient.  We shall use this space in the simplest case $k=\Q$.

\medskip 
We saw in the previous section that Grothendieck's theory of the \'etale fundamental group of schemes provides a common ground for Galois theory (of field extensions) and topological covering spaces.  It turns out that the adele class space in the  case $k=\Q$, whose origin through the Bost-Connes system is intimately related to class field theory in the cyclotomic case, also provides a representation of finite abelian extensions of the field $\Q$ of rational numbers in terms of coverings, as shown in the recent paper:  ``Knots, primes and class field theory"\footnote{arXiv:2501.06560, by A. Connes and C. Consani.}. We shall now briefly explain how this goes and first describe the various terms used.  Gauss,  in the cyclotomic case, and Abel, for Galois extensions with commutative Galois group, anticipated Galois theory.  The theorem of Kronecker-Weber shows that a finite abelian (\ie with commutative Galois group) extension of $\Q$ is contained in a cyclotomic extension $\Q\left(\zeta_n\right)$ obtained by adjoining a primitive $n$-th root of unity.  Two key notions play a role in the proof of this theorem.

\subsubsection{Ramification} The first is the notion of ramification which is at the origin of ordinary class field theory in the sense of Takagi, dealing with abelian extensions of number fields.  An abelian extension $L$ of  $K$ is characterized by a ``ray class group" of divisors. These groups  are constructed within the base field $K$ and govern the decomposition type in $L$ of primes $\mathfrak{p}$ of $K$.  A prime $\mathfrak{p}$ is ramified in a finite extension $L$ of $K$ if, in its decomposition as a product of prime ideals in $L$, a term $\mathfrak{P}^e$ appears with power $e>1$.   This occurrence is intimately related to the multiplicity of roots of polynomials.  The existence of a double root of a polynomial is governed by the vanishing of its discriminant, which is the square $\Delta$ of the product of differences $(\theta_i-\theta_j)$ of the roots, an expression which is symmetric and hence computable in terms of the coefficients of the polynomial. Moreover when the roots are algebraic integers the discriminant is an integer and it is natural to expect that this integer is divisible by a prime $p$ if and only if this prime is ramified in the associated extension.  This however cannot be right since $\Delta$ is not invariantly defined in terms of the field extension. 
One can, as an exercise, see that, while the two polynomials $x^2-3$ and  $x^2-5$ have a discriminant divisible by $4$,  the prime $2$ is ramified in $\Q(\sqrt 3)$ and unramified in $\Q(\sqrt 5)$. The reason behind this discrepancy is that while the only algebraic integers in $\Q(\sqrt 3)$ are of the form $a+b\sqrt 3$ with $a,b\in\Z$, there are in some sense more algebraic integers in $\Q(\sqrt 5)$,  since the golden ratio $\frac{1}{2} \left(\sqrt{5}+1\right)$ is an algebraic integer.
In fact one associates to a finite extension $L$ of $\Q$ the integer 
$$
d_L:=d\left(\alpha_1, \ldots, \alpha_n\right)=\operatorname{det}\left(\left(\sigma_i \alpha_j\right)\right)^2
$$
where the $\alpha_j$ form a basis  of the free abelian group formed of algebraic integers in $L$ and the $\sigma_i$ are the various embeddings of $L$ in an algebraic closure $\overline\Q$ of $\Q$. With this definition of the discriminant of an extension it is true that a prime $p$ is ramified in a finite extension $L$ of $\Q$ if and only if it divides $d_L$. For the cyclotomic extension $L=\Q\left(\zeta_n\right)$ where $\zeta_n$ is a primitive $n$-th root of $1$,  the algebraic integers in $L$ are integral combinations of roots of unity and  it follows that an odd prime number $p$ is ramified in $\mathbb{Q}(\zeta_n)$ if and only if $p$ divides $n$, while $2$ is ramified if and only if $4$ divides $n$.

\subsubsection{Localization,  local fields} The second notion used in the proof of the Kronecker-Weber  theorem is that of ``localization''. It makes sense both at the ring level and at the field level and we shall describe it for the ring $\Z$ and the field $\Q$. Given a prime ideal $\mathfrak{p}$ in a  ring $R$ one localizes $R$ at $\mathfrak{p}$ by adjoining to $R$ the inverses of all elements which do not belong to $\mathfrak{p}$.  The notion of prime ideal is tailored so that this process of localization is possible:  a proper ideal is prime if and only if its complement is stable under multiplication. Thus for $R=\Z$ and $p$ an ordinary prime, the ideal of multiples of $p$ is prime and by localization one obtains the ring $\Z_{(p)}$ of fractions whose denominator is prime to $p$.  This ring is a ``local'' ring, \ie its non-invertible elements  form an ideal.\endnote{A  commutative ring is called a {\it local  ring} if it has a unique  maximal ideal.} In fact  in $\Z_{(p)}$ the non-invertible elements are the multiples of $p$ and they form a (unique) maximal ideal.  

\medskip

In this case of $R=\Z$,  there is another interesting prime ideal which is the ideal $\eta=\{0\}$. It is prime because $\Z$ has no zero divisor. The localization $\Z_{\eta}$ is the field $\Q$ of rational numbers and as a point of the scheme ${\rm Spec}\, \Z$ the prime ideal $\eta$ is the generic point whose closure contains every other point of ${\rm Spec}\, \Z$. To get familiar with the topology of ${\rm Spec}\, \Z$ note that the closed subsets correspond  to ideals; more precisely, given an ideal $J\subset \Z$, the associated closed set is the set of prime ideals containing $J$,  $\mathfrak{p}\supset J$. When $J=\{0\}$ one gets that ${\rm Spec}\, \Z$ itself is closed, and otherwise there exists an integer $n$ such that $J=n\Z$ and the corresponding closed set is the finite set of ordinary primes that divide $n$. Thus the only closed set containing the generic point $\eta$ is ${\rm Spec}\, \Z$!

\medskip 
For fields the localization works by singling out a class of fields called ``local fields''.  This notion emerged after Hensel's discovery of the field  $\Q_p$ of $p$-adic numbers which we already met in  Section  \ref{padics}.  They form a locally compact field under the non-discrete topology defined by the distance $d_p(x,y):=p^{-\nu_p(x-y)}$ associated to the $p$-adic valuation. With this notion of local field one can then define the {\em places} of a global field, and it will suffice to describe them for the field $\Q$ of rational numbers.  They give the various ways of localizing  a global field. This can of course be done by embedding $\Q\subset \R$, which amounts to the completion for the ordinary topology of real numbers. But for each prime $p$ the inclusion $\Q\subset \Q_p$ also gives a place and all places are obtained in this way: they form the set $\{\infty\}\cup \{p\in \N\mid  p \  {\rm prime}\}$. 
The process of localization simplifies matters and in particular local class field theory is considerably easier than the global one. In particular the abelian extensions of the $p$-adic field are well understood and their Galois theory is governed by the multiplicative group $\Q_p^\times$. This is slightly incorrect since this multiplicative group is non-compact but becomes right if one decides to only consider the integral powers of the Frobenius automorphism when dealing with the unramified part of the abelian extensions, \ie the part obtained by an extension of the field $\F_p$. The group $\Q_p^\times$ is the product  $p^\Z\times \Z_p^*$. While the powers of $p$ correspond to the powers of the Frobenius automorphism, the group $\Z_p^*$ of units of the ring $\Z_p$ of $p$-adic integers describes the Galois group of the ``wildly ramified"\endnote{For $\mathbb{Q}_p\left(\zeta_{p^n}\right)$, the key facts are:
The degree of the extension is:
$$
\left[\mathbb{Q}_p\left(\zeta_{p^n}\right): \mathbb{Q}_p\right]=\varphi\left(p^n\right)=p^{n-1}(p-1)
$$
where $\varphi$ is Euler's totient function.
The ramification index $e$ of this extension is also $p^{n-1}(p-1)$, since the entire extension is totally ramified (the residue field doesn't change).
 Therefore, since $e$ is divisible by $p$, the extension is wildly ramified as soon as $n \geq 2$.
For $n=1$, $\zeta_p$ lies in an extension of degree $p-1$, which is tamely ramified if $p>2$.} extension obtained by adjoining the $p^n$-th roots of unity for all $n$.  

\subsubsection{Kronecker-Weber  theorem}
Using localization gives the proof of the Kronecker-Weber  theorem in the form:

 Let $K / \mathbb{Q}$ be a finite abelian extension of $\Q$. There exists a cyclotomic extension $\mathbb{Q}\left(\zeta_n\right) / \mathbb{Q}$ where $\zeta_n$ is a primitive $n$-th root of unity, such that $K\subset \mathbb{Q}\left(\zeta_n\right)$ and that the primes at which $K$ is ramified are those at which $\mathbb{Q}\left(\zeta_n\right)$ is ramified. 	

\medskip 

Localizing at the primes ramified in $K$, one defines an $n$-th root of unity whose ramification imitates the ramification of $K$, and after adjoining to $K$ this root of unity one shows that $K\subset \mathbb{Q}\left(\zeta_n\right)$ using the fundamental result that there exists no non-trivial unramified extension of $\Q$, \ie that ${\rm Spec} \,\Z$ is simply connected. Thus a key ingredient of the proof is this result conjectured by Leopold Kronecker and proved by Hermann Minkowski, asserting that any non-trivial extension of $\Q$ is ramified at some prime. It played a major role in the above analogy between the three-sphere and  ${\rm Spec} \,\Z$.

\subsubsection{Brauer group}
The above tools of ramification and localization allowed Helmut Hasse in the local case to determine the division algebras over a local field, as we saw in Chapter \ref{Duality}, and allowed R.~Brauer, H.~Hasse, and E.~Noether to show that every central division algebra over a number field is cyclic. The link with ramification is that in the local case a central division algebra $D$ of dimension $n^2$ over a local field $k$ contains a subfield $L$ of degree $n$ which is unramified over $k$.  Thus noncommutativity eliminates the problem of ramification. In fact Emmy Noether strongly advocated that the noncommutative theory of algebras should be used for a better understanding of commutative algebraic number theory, in particular class field theory.

\subsubsection{${\rm Spec} \,\Z$ and a curve over $\mathbb{F}_1$}
 
 At first glance, the abstract definition of {\it places} of a global field might seem unnecessary or overly formal. However, this abstraction becomes illuminating when examined in the simpler context of function fields — that is, fields of functions on algebraic curves defined over a finite field $\F_q$. In this setting, one learns that places correspond to the orbits of the Frobenius automorphism acting on the points of the curve defined over an algebraic closure of $\F_q$. These orbits are finite, and their cardinality equals the degree — over the constant field $\F_q$ — of the residue field at the corresponding place. 

Returning to the case of the rational number field $\Q$, the degree of the place associated to a prime $p$ is naturally replaced by the real number $\log\,p$. One is thus led to expect that the role of the Frobenius orbit is played by a circle of length $\log\,p$. In the function field case, the union of all Frobenius orbits over all places recovers the set of points of the curve (associated to the function field) defined over the algebraic closure of $\F_q$.

\begin{center}
\centering
\includegraphics[scale=0.7]{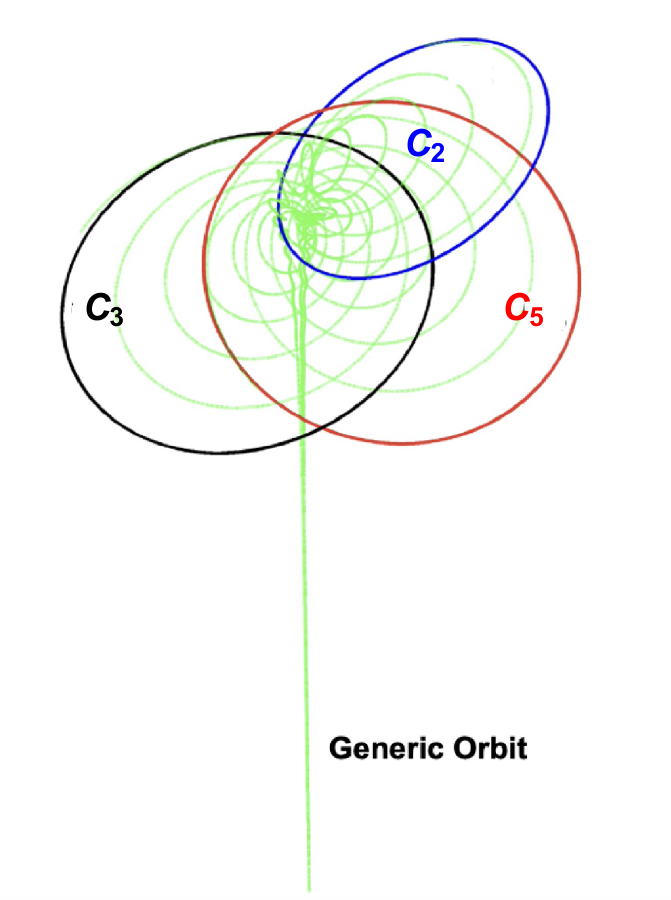}\\
\end{center}
\medskip

This raises an obvious question: in what sense can we think, following Manin's suggestion,  of the ring $\Z$ as a ring of polynomials over  the mysterious $\mathbb{F}_1$ that should play the role of the field of constants?  The finite field $\F_p$ ought to be an extension of $\mathbb{F}_1$ with degree $\log \,p$ in a suitable sense! In particular we need an incarnation of $\F_1$ such that each $\F_p$ ``contains'' it! This at first sight seems ridiculously impossible, and it is so as long as one remains a prisoner of the set-theoretic incarnation of a field.  But it turns out\footnote{Alain Connes and Caterina Consani, {\it On the metaphysics of $\F_1$}, Atti Accad. Naz. Lincei Cl. Sci. Fis. Mat. Natur. 35 (2024),
 no. 1, pp. 121-154.}  that, once one extends the notion of abelian group using the functorial approach, \ie viewing an abelian group as a covariant functor from finite pointed sets to pointed sets, there exists indeed an ``absolute base'' on which all finite fields become rooted.  This base is the identity functor from finite pointed sets to pointed sets and it is tempting to try it as an incarnation of $\F_1$.

\medskip

The first fact that one finds is that there is a ``naive'' definition of the dimension of a ``vector space over $\F_1$'', \ie of  a covariant functor from finite pointed sets to pointed sets. Such a functor $E$ can be evaluated on the pointed set $1_+:=\{*,1\}$ formed of the base point $*$ and the element $1$; moreover, the higher levels, \ie the pointed sets $E(k_+)$ where  $k_+:=\{*,1,\ldots ,k\}$,
and their functorial properties allow one to define a substitute for addition.  This substitute coincides with the addition in the abelian group $A$ when one deals with the associated functor $HA$ which is defined by associating to a pointed set $X$ the set of $A$-valued divisors on $X$ which vanish on the base point.  Note that in that case one has $HA(1_+)=A$. The naive notion of dimension of a functor $E$ is then given by the smallest cardinality of a subset $Z$ of $E(1_+)$ such that the sums over subsets of $Z$ cover  $E(1_+)$.  Note that one is not allowed to use multiples of the same element; only the coefficients $0,1$ are allowed.  Thus for every $x \in E\left(1_{+}\right)$ one requires that there exist $\alpha_j \in\{0,1\}, j \in Z$ such that $x=\sum_{j\in Z} \alpha_j j \in E\left(1_{+}\right)$.

\medskip

Coming back to the finite field $\F_p$ one gets that its dimension\footnote{Indeed there are $2^d$ subsets of a set with $d$ elements so that $p\leq 2^d$; using base $2$, \ie powers of $2$ from $1=2^0$ to $2^{n-1}$ where   $n$  is  the smallest integer such that $p\leq 2^n$, one gets $d=\lceil \log_2(p)\rceil$.} over $\F_1$ is $d=\lceil \log_2(p)\rceil$ where $\lceil x\rceil$ is the ceiling function, \ie the smallest integer larger than or equal to $x$, while $\log_2(x):=\log(x)/\log 2$ is the logarithm with base $2$. This shows that the naive notion of dimension over $\F_1$  comes close to giving  the right answer except for the factor $\log 2$ and for being integer-valued.  Moreover the role of the base $2$ in the proof suggests  writing  integers as polynomials, \ie as sums of powers of $2$ with coefficients in $\{0,1\}$, but this does not work since one only obtains non-negative integers in this manner! Fortunately it turns out that any element of $\Z$ can be written in a unique manner as a polynomial $P(-2)$, \ie as a sum of powers of $-2$ with coefficients in $\{0,1\}$.  This fact plays a key role in the Riemann-Roch formula\footnote{A.~Connes, C.~Consani, {\it Riemann-Roch for the ring $\Z$}. C. R. Math. Acad. Sci. Paris 362 (2024), 229-235.} for Arakelov divisors $D$ on $\spzb$, where $ \deg_2 D$ denotes the degree of $D$ in base $2$, \ie $\deg D/\log 2$,
\begin{equation}\label{rrforq1}
\dim_{\F_1}H^0(D)-\dim_{\F_1}H^1(D)=\bigg\lceil \deg_2 D\bigg\rceil'	+1
\end{equation}
where $\lceil x \rceil'$ is the right-continuous function which agrees with ceiling$(x)$ for $x>0$ non-integer and with $-$ceiling$(-x)$ for $x<0$ non-integer.

\subsubsection{The class field counterpart of the curve}
The idele class  group $C_\Q=\Q^\times\backslash {\rm GL}_1 (\A_\Q)$ of $\Q$ acts by multiplication on the adele class space $\Q^\times\backslash \A_\Q$ and, as briefly explained in the Introduction, the double quotient $X_\Q:=\Q^\times\backslash \A_\Q/{\widehat\Z}^*$ plays the role of the Picard monoid $\Pic(\spzb)$ of the arithmetic curve $\spzb$. In this picture, the union $\mathcal X_\Q$ of the periodic orbits $C_p$ (representing the finite primes), the archimedean orbit $C_\infty$ and the generic orbit $\R_+^*$ is identified as the pullback of the covering $X_\Q \to X_\Q/\R_+^*$ under the \emph{universal Abel-Jacobi map}
\[
\Theta: \spzb \longrightarrow \Jac(\spzb) \cong X_\Q/\R_+^*.
\]
\[
\xymatrix{
\mathcal{X}_\Q \ar[r] \ar[d] & X_\Q \ar@{->>}[d] \\
\spzb \ar[r]^{\Theta} & \Jac(\spzb)
}
\]
The Jacobian, $\Jac(\spzb):= \Pic(\spzb)/\R_+^*$, is described in terms of  divisor classes modulo principal divisors. An arithmetic divisor associates to every place $v$ of $\Q$ an element $n_v$ of $\Z\cup \{+\infty\}$ such that 
\begin{itemize}
\item The set of $v$ such that $n_v<0$ is finite.
\item One has $n_\infty\in \{0,\infty\}$.
\end{itemize} 
The universal Abel-Jacobi map associates to every place $v$ the divisor which is $\infty$ at $v$ and $0$ elsewhere. It associates to the generic point $\eta$ of $\spzb$ the divisor which is $0$ everywhere. Its inverse image in $X_\Q$ is the generic orbit $\R_+^*$ which is dense in $X_\Q$.
The covering $\mathcal X_\Q$ of $\spzb$  
gives a natural class field counterpart of the hypothetical ``curve'' associated above to $\spzb$.  Ideally the points of this hypothetical curve would be described in terms of solutions of equations associated to each prime $p$ (more generally to each place of $\Q$) and the class field counterpart tells us that they should form a circle of length $\log p$, but one obtained without breaking the Galois ambiguity, whereas the class field counterpart admits a natural group structure and hence a preferred origin. 
For each prime $p$, the subgroups of $\R$ which are isomorphic to the additive group $\Z[1/p]$ of fractions whose denominator is a power of $p$ form the periodic orbit $C_p$ of length $\log p$ under the action of $\R_+^*$.  Under the product law on $\R$ the product of elements of $C_p$ (\ie the set of sums of products of elements of the subgroups) is still an element of $C_p$ and the element $\Z[1/p]\subset \R$ is the neutral element for this group law, thus breaking the Galois ambiguity.

\medskip 

We now describe a natural functor which associates to any 
finite abelian extension $L$  of $\Q$ a finite cover  $X^L_\Q\to X_\Q$ defined as the double quotient
$$
X^L_\Q:=\Q^\times \backslash \A_\Q/W,  
$$
where $W\subset {\widehat\Z}^*$  is the kernel $W=\ker\left({\widehat\Z}^*\to {\rm Gal}(L/\Q) \right)$ of the canonical group homomorphism from the Galois group ${\widehat\Z}^*$ of the maximal abelian extension of $\Q$ to the Galois group of $L$. One has by construction a surjective map 
$
\pi^L: X^L_\Q\to X_\Q
$.
The group $G={\rm Gal}(L/\Q)$ acts transitively on each fiber, and we say that the cover is unramified at $x\in X_\Q$ when $G$ acts freely on the fiber $\{y\mid \pi^L(y)=x\}$.  
There exists a smallest finite set $R$ of places such that 
$$
x\in X_\Q, \ x_v\neq 0\  \forall v\in R\Rightarrow X^L_\Q\ \text{unramified at}\  x.
$$
The contravariant functor $L\to \left( \pi^L: X^L_\Q\to X_\Q\right)$ fulfills the following properties: 
\begin{enumerate}
	\item For $L\neq\Q$, the finite set $R$ of places at which the cover ramifies is the union of the archimedean place with the set of primes at which $L$ ramifies.
	\item Let $p\notin R$. Then the monodromy of $C_p$ in $X^L_\Q$ is the element of $G$ given by the Frobenius ${\rm F r o b}_{p}$.
	\item The connected components of the inverse image of $C_p$ are circles labeled by the places of $L$ over the prime $p$.
\end{enumerate}
Thus one obtains in this manner a geometric counterpart, of adelic nature, of the Grothendieck framework of \'etale covers.
\section{Absolute Galois group of $\Q$, dessins d'enfants}
The Galois group $ \operatorname{Gal}(\overline{\mathbb{Q}} / \mathbb{Q})$ of the algebraic closure $ \overline{\mathbb{Q}} $ of $\Q$ is by definition the group of automorphisms of the field of complex numbers which are algebraic. In spite of its simple definition this group  
is still quite mysterious.  It is a huge profinite group which so far does not admit a direct description as an abstract group. It is conjectured that it surjects continuously onto any finite group. The conjecture that the absolute Galois group $G = \operatorname{Gal}(\overline{\mathbb{Q}}/\mathbb{Q}) $ surjects continuously onto any finite group is the same as the inverse Galois problem, which asks whether every finite group  $H$  can appear as the Galois group of some finite Galois extension of  $\mathbb{Q}$. \newline

\medskip

In his Esquisse d'un programme (1984), Alexandre Grothendieck\footnote{Written as his proposal for CNRS.} explained that  this absolute Galois group  $ \operatorname{Gal}(\overline{\mathbb{Q}} / \mathbb{Q})$ has a faithful action on the ``dessins d'enfants''  enabling one to visualize  the Galois theory of algebraic number fields. He describes his reaction as follows:
\begin{quote} {\it ``This discovery, which is technically so simple, made a very strong impression on me, and it represents a decisive turning point in the course of my reflections, a shift in particular of my centre of interest in mathematics, which suddenly found itself strongly focused. I do not believe that a mathematical fact has ever struck me quite so strongly as this one, nor had a comparable psychological impact. This is surely because of the very familiar, non-technical nature of the objects considered, of which any child's drawing scrawled on a bit of paper (at least if the drawing is made without lifting the pencil) gives a perfectly explicit example. To such a dessin, we find associated subtle arithmetic invariants, which are completely turned topsy-turvy as soon as we add one more stroke."}
\end{quote}
A  ``dessin d'enfant", child's drawing, is a way to encode a finite covering of the two-sphere ramified only at three points.
\begin{center}
\centering
\includegraphics[scale=0.7]{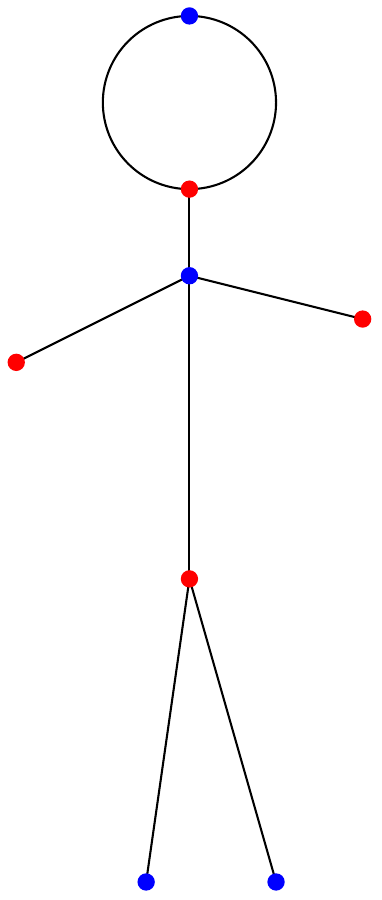}\\
\end{center}
 It is by definition a finite connected bipartite graph (the vertices are of two kinds and the end points of each edge are of different kinds) endowed with a cyclic ordering of the edges emanating from any vertex. In the drawing the cyclic ordering comes from the rotation in the counterclockwise direction. The two kinds of vertices encode the two generators $x,y$ of the free group $F_2$. This group acts on the set of edges as follows: the generator $x$ (say corresponding to blue) replaces each edge by the edge with the same blue vertex but next in the cyclic ordering. The generator $y$ (associated to red) acts similarly by moving each edge to the next in cyclic order having the same red vertex. The obtained action of $F_2$ on the set $\Delta^1$ of edges of the graph is transitive and one obtains a natural bijection which associates to a dessin d'enfant the conjugacy class of the isotropy subgroup of any of its edges.\newline
 
 \centerline{\bf Dessins d'enfants $\leftrightarrow$ Conjugacy classes  of subgroups $H\subset F_2$, $F_2/H$ finite} 

\vspace{0.5cm}

Now the conjugacy classes of subgroups of finite index in $F_2$ are insensitive to replacing $F_2$ by its profinite completion $\widehat F_2$, provided one only considers closed subgroups of finite index in this compact topological group. Moreover   $\widehat F_2$ is the \'etale fundamental group of the 
 scheme  $S=\mathbb{P}^1 \setminus\{0,1, \infty\}$ over the algebraically closed field $\overline{\mathbb{Q}}$. Indeed this can be seen using instead of $\overline{\mathbb{Q}}$ the other algebraically closed field $\C$ of complex numbers and the geometry of the Riemann sphere minus three points, $\mathbb{P}^1(\C) \setminus\{0,1, \infty\}$, whose topological fundamental group is $F_2$. \newline 
 Finally the group $ \operatorname{Gal}(\overline{\mathbb{Q}} / \mathbb{Q})$  appears naturally in the exact sequence of \'etale fundamental groups
$$1 \rightarrow \pi_1^{et}\left(S_{\overline{\mathbb{Q}}}\right) \rightarrow \pi_1^{et}\left(S_{\mathbb{Q}}\right) \rightarrow \operatorname{Gal}(\overline{\mathbb{Q}} / \mathbb{Q}) \rightarrow 1$$
and this induces a canonical homomorphism from  $ \operatorname{Gal}(\overline{\mathbb{Q}} / \mathbb{Q})$ to the group ${\rm Out}(\widehat F_2)$ of classes of automorphisms of $\widehat F_2$ modulo inner ones. Thus one obtains in this way a canonical action of $ \operatorname{Gal}(\overline{\mathbb{Q}} / \mathbb{Q})$ on conjugacy classes of subgroups of finite index in $F_2$ and hence a canonical action on the dessins d'enfants!\newline
The program of understanding this faithful action of $ \operatorname{Gal}(\overline{\mathbb{Q}} / \mathbb{Q})$ on the dessins d'enfants, enabling us to ``see" the Galois theory of algebraic number fields, was proposed by Grothendieck when he was a candidate at CNRS in 1984.  It has since then generated a great amount of research and understanding of this deep relation involving the algebraic geometry of curves defined over 
$\overline{\mathbb{Q}}$, geometry of triangulations, etc.

\medskip 

Besides the strong relation with Galois theory, another reason for mentioning this development is the following result of Francis Brown in the context of mixed Tate motives which will relate to the final  section of this chapter. He proved the following theorem\footnote{Annals of Mathematics, Vol. 175, No. 2 (2012), pp. 949-976.}: Let $\mathcal{M} \mathcal{T}(\mathbb{Z})$ denote the category of mixed Tate motives unramified over $\mathbb{Z}$. It is a Tannakian category with Galois group $\mathcal{G}_{\mathcal{M} \mathcal{T}}$. Let ${\mathcal{M} \mathcal{T}}^{\prime}(\mathbb{Z})$ denote the full Tannakian subcategory generated by the motivic fundamental group of $\mathbb{P}^1 \setminus\{0,1, \infty\}$ and denote its Galois group by $ \mathcal{G}_{\mathcal{M} \mathcal{T}^{\prime}}$. 

\medskip 

{\bf Theorem.}
{\it The map $\mathcal{G}_{\mathcal{M} \mathcal{T}} \rightarrow \mathcal{G}_{\mathcal{M} \mathcal{T}^{\prime}}$ is an isomorphism.}

 \section{Differential Galois theory}

{\it Differential  Galois theory}, initiated by Picard and Vessiot towards the end of the 19th century
and modeled on the ideas of  Galois and Lie, 
plays, for differential equations,
 the same role as the classical Galois theory for
algebraic equations. It was deeply
renewed in the early 1980s under the influence of the
work of Ramis, Sibuya, Martinet and Malgrange
as well as that  of \'Ecalle on resurgence. But first let us discuss a bit of the history of the subject.

\medskip

One of the key motivating results for the development of this theory comes from Liouville's 
theorem\endnote{Liouville, Joseph (1833). {\it Premier mémoire sur la détermination des intégrales dont la valeur est algébrique}, Journal de l'\'Ecole Polytechnique, tome XIV: 124–148. Liouville published at least 3 papers on this subject in 1833, which began his program; the general theorem appeared in his {\it Mémoire sur l'intégration d'une classe de fonctions transcendantes}, J. reine angew. Math. 13 (1835), 93–118.}, which provides a criterion for the elementary integrability of certain functions, as in the famous Gaussian integral.
Liouville's theorem states that certain integrals cannot be expressed in terms of elementary functions, which are sums, products, and compositions of rational functions, exponentials, logarithms, and algebraic functions. One striking example of such a result is the non-elementary nature of the indefinite Gaussian integral
\[
I = \int e^{-x^2} \, dx,
\]
which is ubiquitous in mathematics  and physics. Liouville's theorem implies that this integral cannot be expressed in terms of elementary functions.
Formally, in the form given by Rosenlicht, Liouville's theorem asserts that, for \( f \) in a differential field \( K \) of characteristic zero with algebraically closed field of constants, an antiderivative \( \int f(x) \, dx \) can be expressed as an elementary function over \( K \) if and only if \( f=v_0'+\sum c_i\, v_i'/v_i \) for some \( v_i \) in \( K \) and constants \( c_i \).

\medskip 

A basic  concept in Picard-Vessiot theory is the notion of a differential field and its extensions. A  {\it differential field} is a field \( K \) equipped with a derivation \( \delta \), which is a map \( \delta: K \to K \) that satisfies the following properties for all \( a, b \in K \):
\[
\delta(a + b) = \delta(a) + \delta(b) \quad \text{(additivity)},
\]
\[
\delta(a b) = \delta(a) b + a \delta(b) \quad \text{(Leibniz rule)}.
\]
The elements of \( K \) that are mapped to zero by \( \delta \) form the \textit{field of constants} of \( K \), typically denoted \( C \). If \( K = \mathbb{C}(x) \), the field of rational functions, then the usual derivative with respect to \( x \), \ie \( \delta(f) = \frac{df}{dx} \), defines a derivation.

\medskip 

Differential Galois theory generalizes the result of Liouville  to the solution of linear differential equations. Given a `linear differential 
equation' of the form:
\[
L(f) = \delta^n(f) +  a_{n-1}  \delta^{n-1}(f)+   \cdots + a_0f=0,         
\]
where \(a_0, a_1, \dots, a_{n-1}\) are  elements of a differential field  $(K, \delta)$,  the goal is to determine the ambiguity in solving the equation, \ie  the algebraic structure of the differential field generated over $K$ by the solutions. The development is parallel to that of Galois theory, where the notion of Galois extension is central.

\medskip 
The key object in Picard-Vessiot theory is the \textit{Picard-Vessiot extension}, which is the minimal differential field extension \( L \) of \( K \) containing all solutions of the differential equation and no new constants (\ie the field of constants of \( L \) is the same as that of \( K \)). This extension plays a role analogous to the splitting field in classical Galois theory.

\medskip 
The \textit{differential Galois group} \( \text{Gal}(L/K) \) is the group of automorphisms of \( L \) over \( K \) that commute with differentiation. This group is a linear algebraic group, and the algebraic structure of this group encodes information about the integrability and algebraic relations among the solutions of the differential equation.

\medskip 

Liouville's theorem is the forerunner of differential Galois theory. Over a differential field containing the integrand, an integral such as $\int e^{-x^2}\,dx$, not already in that field, has the additive group as differential Galois group, whether the result is an elementary function, as for the logarithm $\int dx/x$, or not. The non-elementary nature of the Gaussian integral is a finer statement, which Liouville's theorem reduces to an algebraic one: there is no rational function $R$ such that $R' - 2xR = 1$. What differential Galois theory characterizes is the solvability {\it by quadratures}, that is, by successive integrations, exponentials of integrals and algebraic operations: a linear differential equation is solvable in this sense if and only if the connected component of the identity of its differential Galois group is a solvable group. For instance the Airy equation $y'' = xy$ has $\mathrm{SL}_2(\mathbb{C})$ as its differential Galois group, and its solutions cannot be obtained by quadratures.

\medskip 

When working with linear differential equations over the complex numbers, particularly those with regular singularities (Fuchsian equations), there is a fundamental topological invariant called the  {\it monodromy group} that captures how solutions behave under analytic continuation.
Consider a linear differential equation
$$\delta(y) = Ay$$
where $A \in \mathrm{Mat}_n(K)$ and $K$ is a differential field of meromorphic functions on some Riemann surface $X$ (typically $\mathbb{C}$ or $\mathbb{P}^1(\mathbb{C})$ minus finitely many points). Let $S = \{s_1, \ldots, s_m\}$ be the set of singularities of the equation.
At any non-singular point $p_0 \in X \setminus S$, we can choose a fundamental system of solutions forming an invertible matrix $Y(z)$. When we analytically continue this solution matrix along a closed loop $\gamma$ based at $p_0$ that avoids the singularities, we generally obtain a different fundamental matrix $\tilde{Y}(z)$. However, since both solve the same linear equation, they must be related by:
$$\tilde{Y}(z) = Y(z) \cdot M_\gamma$$
for some constant invertible matrix $M_\gamma \in \mathrm{GL}_n(\mathbb{C})$.
The  monodromy group is the subgroup of $\mathrm{GL}_n(\mathbb{C})$ generated by all such matrices $M_\gamma$ as $\gamma$ varies over all closed loops in $\pi_1(X \setminus S, p_0)$. This gives a representation
$$\rho: \pi_1(X \setminus S, \, p_0) \to \mathrm{GL}_n(\mathbb{C})$$
and the monodromy group is the image of this representation.

\medskip 
Around 1900 Schlesinger had shown that for a rational linear
differential equation of the Fuchs type, with regular singularities,   the differential Galois group coincides with the Zariski closure of the monodromy group in $\mathrm{GL}_n(\mathbb{C})$. This remarkable result bridges the transcendental theory (analytic continuation) with the algebraic theory (differential Galois group), showing that the algebraic relations among solutions are completely determined by their monodromy behavior. He also remarked
that this result is no longer true in the general case of
irregular singularities. In 1985 Ramis showed how to modify this result so that
 it remains valid (for the 
local Galois group)
in the general case.
This requires adding to the formal monodromy two groups,
the exponential torus and
the wild branching group, which comes from the
Stokes  multipliers (exponentials
of the  `alien  derivatives' of \'Ecalle). This allows the
formulation in Galoisian terms
 of the ambiguity inherent in summation procedures,
as in the Stokes phenomenon.

\medskip

This allowed J.-P.  Ramis to develop in depth the
applications to  analysis of
the intuitions of Galois on the theory of ambiguity, 
and to show for example that any semi-simple
algebraic group is a local differential Galois group.
 Let us quote Ramis on Galois:

\begin{quotation}

\noindent {\it  ``It is impossible to know whether Galois had any idea
of the Stokes phenomenon and its Galois nature. [...] On the other hand I am
certain that he understood the `Galoisian' nature of certain transformations
 in complex analysis (ambiguities) like the
 recalibration of exponentials (whose prototype
is the replacement in all formulas of $e^{1/x}$ 
by $\lambda \,e^{1/x}$, $\lambda$ being a fixed non-zero complex number)."}
\end{quotation}

The Ramis exponential torus encodes exactly this recalibration
of the exponentials that appear in the formal solutions.\endnote{
Ramis's notion of the ``recalibration of exponentials'' refers to the following phenomenon: the solutions of differential equations with irregular singularities involve exponential terms like \( e^{-1/x} \), and replacing these terms by \( \lambda e^{-1/x} \), with \( \lambda \in \mathbb{C}^\times \), yields other solutions which have the same asymptotic expansion. This is a genuinely \emph{Galoisian ambiguity}. We give an elementary example which illustrates it beyond the linear case. 
Consider the nonlinear differential equation
\[
\frac{dy}{dx} = -\frac{1}{x^4} - \frac{2}{x}\, y + y^2.
\]
A standard technique to analyze such Riccati equations is to reduce them to second-order linear equations. Writing \( y(x) = -u'(x)/u(x) \) one obtains the linear equation
\[
u'' + \frac{2}{x}\, u' - \frac{1}{x^4}\, u = 0,
\]
which has an irregular singularity at \( x = 0 \). Its solutions are the linear combinations \( u=\alpha\, e^{1/x}+\beta\, e^{-1/x} \) of the two exponentials \( e^{1/x} \) and \( e^{-1/x} \), so that the general solution of the Riccati equation is
\[
y(x) = \frac{1}{x^2}\,\frac{1-c\,e^{-2/x}}{1+c\,e^{-2/x}}, \qquad c=\beta/\alpha \in \mathbb{P}^1(\mathbb{C}).
\]
When \( x \) tends to \( 0 \) through positive values, the term \( e^{-2/x} \) is smaller than any power of \( x \), so that all these solutions, for \( c\neq \infty \), have the same asymptotic expansion \( y\sim 1/x^2 \): the constant \( c \) is invisible in this expansion. 
The differential Galois group of the linear equation is here the \emph{exponential torus}: it is the group \( \mathbb{C}^\times \), where \( \lambda \) acts by \( e^{-1/x} \mapsto \lambda\, e^{-1/x} \) and \( e^{1/x} \mapsto \lambda^{-1} e^{1/x} \), the product of the two exponentials being equal to \( 1 \). This action is linear on the solutions \( u \), but it becomes \emph{nonlinear} on the solutions \( y \) of the Riccati equation, on which it replaces \( e^{-2/x} \) by \( \lambda^2 e^{-2/x} \), \ie \( c \) by \( \lambda^2 c \).

In this example the exponentials are not multiplied by divergent power series, and there is no Stokes phenomenon. The latter is a different source of ambiguity, which appears when the formal solutions involve divergent series. The simplest example is Euler's equation \( x^2 y' + y = x \), whose formal solution \( \sum_{n\geq 0} (-1)^n\, n!\, x^{n+1} \) diverges for all \( x\neq 0 \). This series can be summed, by Borel's method, in every direction except that of the negative real axis, and the two sums obtained on each side of this axis differ by \( 2\pi i\, e^{1/x} \), a multiple of the solution \( e^{1/x} \) of the homogeneous equation \( x^2 y' + y = 0 \). The passage from one sum to the other is a \emph{Stokes automorphism}: unlike the elements of the exponential torus, it does not rescale the exponentials, but adds to a solution a multiple of an exponentially small one.}

\medskip 

For the wild branching group,
the main difficulties are related to
the analysis of the summation procedures of the divergent series,
but there is much to be gained by reformulating everything in terms of
the Riemann-Hilbert correspondence.\footnote{Called, ironically, the ``good Lord's theorem" (théorème du bon Dieu) by Grothendieck, who held that Mebkhout's part in it had been denied.}  The origin of this terminology can be traced to Hilbert's 21st problem, one of the celebrated 23 problems he posed in his influential address at the International Congress of Mathematicians in Paris in 1900. The 21st problem, often referred to as the {\it Riemann-Hilbert problem}, concerns the existence of a linear differential equation with prescribed monodromy. More precisely, given a monodromy representation, Hilbert asked whether one can construct a corresponding Fuchsian differential equation.

\begin{quote}
{\it ``21. Proof of the existence of linear differential equations having a prescribed monodromic group. In the theory of linear differential equations with one independent variable z, I wish to indicate an important problem, one which very likely Riemann himself may have had in mind. This problem is as follows:
To show that there always exists a linear differential equation of the Fuchsian class, with given singular points and monodromic group. The problem requires the production of n functions of the variable z, regular throughout the complex z-plane except at the given singular points; at these points the functions may become infinite of only finite order, and when z describes circuits about these points the functions shall undergo the prescribed linear substitutions."}\\
---David Hilbert, Mathematical  Problems, Address to the 2nd International  Congress of Mathematicians, Paris, France, August 1900, translated by M. W. Newson.\endnote{
Hilbert's 21st problem asked if a Fuchsian system always exists with given singular points and given monodromy representation. For decades, Josip Plemelj's 1908 work was thought to be a complete solution. However, Andrey Bolibruch provided a counterexample in 1989, showing that not every monodromy representation with given singular points can be realized by a Fuchsian system. Bolibruch, and independently Kostov, later showed that irreducible monodromy groups can be realized by Fuchsian systems.
The original Riemann-Hilbert problem then led to the broader Riemann-Hilbert correspondence for algebraic varieties. In this regard,  Pierre Deligne around 1970  established an equivalence between regular singular flat connections and representations of the fundamental group. More recently  Masaki Kashiwara and, independently, Zoghman Mebkhout further extended it to more general systems, showing in the 1980s a correspondence between regular holonomic D-modules and perverse sheaves. This evolution transformed a specific problem into a fundamental link across analysis, algebra, and topology.}

\end{quote}

\medskip 

The theory of {\it Tannakian categories},  initiated by Grothendieck
in his work on  motives (to reconstruct the motivic Galois group)
and developed by Saavedra then Deligne, 
 is a key that allows one 
to  understand these results better and
in many other circumstances to translate a geometrical situation in terms of
 group representations. This is the case in particular
for the study of differential equations and
the Riemann-Hilbert correspondence. 
 It allows one in particular to place
 the  differential  Galois theory
in the same perspective as that of motives.
It also plays a key role in the geometric counterpart
of the {\it Langlands Program}, which is the transposition of the Langlands 
correspondence from the case of function fields
over a finite field
to that of function fields
over $\C$, that is, Riemann surfaces.

\section{$L$-functions}

  The {\it Riemann hypothesis} (RH)  has been extended far beyond its original formulation to the question of localization of the zeros of $L$-functions. There are  a number of constructions of $L$-functions coming from three different sources: Galois representations, automorphic forms and arithmetic varieties.  In the case of function fields one is dealing with Weil numbers and one knows a great deal  about  their Galois theory using results such as those of Honda and Tate. In some sense the $L$-functions  play a role in modern mathematics similar to the role of polynomials in ancient mathematics, while the explicit formulas play the role of the expression of the symmetric functions of the roots in terms of the coefficients of the polynomial. If one follows this line of thought, the RH should be seen only as a first step since in the case of polynomials one should not feel that one has understood the zeros
once one proves that they  are, say, real numbers. In fact Galois formulated precisely the problem as that of finding all numerical relations between the roots of an equation, with the  trivial ones being given by the symmetric functions.  These extra relations, when determined, will reveal 
a complete understanding of the zeros as obtained, in the case of polynomials, by Galois theory.

 \section{The cosmic Galois group}
 
\begin{quote}
{\it ``The increasingly evident  relationship between the Grothendieck-Teichmüller group on one hand, and the renormalization group of Quantum Field Theory on the other, is probably only the first manifestation of a symmetry group of the fundamental constants of physics, a sort of cosmic  Galois group!" } \\
― Pierre Cartier (2000), as quoted by A. Connes and M. Marcolli
\end{quote}

\begin{figure}[H]
\begin{center}
\includegraphics[width=230bp]{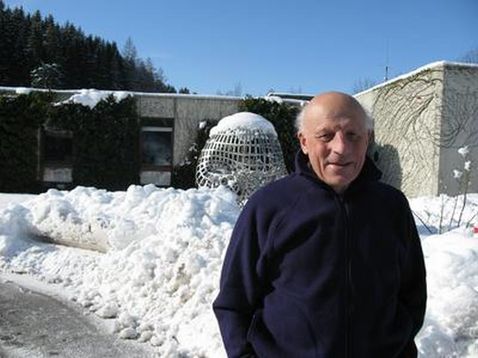}
\end{center}
\caption{Pierre Cartier (1932-2024) in 2009. Photo: Renate Schmid, Oberwolfach Photo Collection, CC BY-SA 2.0 de.}
\end{figure}

 In his article for the fortieth anniversary 
of the IHES, entitled  ``A mad day's work"\footnote{Cartier, Pierre, \emph{La folle journ\' ee, de Grothendieck à Connes et Kontsevich. Évolution des notions  d'espace et de sym\' etrie}. Publications Math\' ematiques de l'IHÉS, Volume S88 (1998), pp. 23-42. English translation: P. Cartier, ``A mad day's work: from Grothendieck to Connes and Kontsevich. The evolution of concepts of space and symmetry", Bull. Amer. Math. Soc. 38 (2001), 389-408.},  
 Pierre Cartier had expressed the hope
of a synthesis between Grothendieck's ideas on motives
and the renormalization in quantum field theory
as  developed  by Alain Connes and Dirk Kreimer. The key to this work, after Kreimer's  discovery of
the underlying Hopf algebra structure of Feynman graphs, was the miraculous
 identity between the recursive process used by physicists
(under the name of renormalization) to eliminate divergences
and Birkhoff's decomposition of the loops  with values in a complex Lie group. Later on, Connes and Matilde Marcolli  realized this dream of Cartier in their joint  work\footnote{A.~Connes, M.~Marcolli,  \emph{Noncommutative Geometry, Quantum Fields and Motives}, Colloquium Publications, Vol. 55, American Mathematical Society, 2008.}. As   Cartier suggested, there is a ``cosmic Galois group'' $U^*$
which governs quantum field theory in physics and contains the
renormalization group as a one-parameter subgroup. This
 cosmic Galois group appears thanks to the 
Riemann-Hilbert correspondence from the geometric classification problem
of equisingular flat connections. The geometric support $B$
of these connections is
given by the
dimensional regularization procedure which
 provides, due to the arbitrariness in the
normalization of the integral in complex dimension
$d=D-z$, a principal fibration $\pi:B\to\Delta$ of the group $\C^*$,
 with base an infinitesimal disk $\Delta$
centered at  $D$.
The fiber  $\pi^{-1}(d)$ of the fibration $B$ over
$d\in \Delta$ is the set of possible normalizations
of the integration in dimension $d$.
The special fiber  $V=\pi^{-1}(D)$ plays a special role
because of the divergences, so that the connection
 is singular on $V\subset B$.
These singularities are not regular and the model
is the Ramis theory in the formal framework.
The category of equisingular flat  connections 
is equivalent to the category of finite-dimensional representations of a
 (unique) affine pro-algebraic   group
 $U^*$. This group is the semi-direct product
by the multiplicative group $\mathbf{G}_m$ (acting by scaling) of the pro-unipotent group
 $U$ whose Lie algebra
$${\rm Lie}(U)=\,\cF(1,2,3,\cdots)$$
is freely generated  by one generator
of degree $n$ for each integer $n \geq 1$.
They showed  that the divergences of the quantum field theory
encode  the action of this
{\em motivic Galois group} explicitly 
 on the set
of physical theories. The  renormalization group
appears as a one-parameter subgroup 
$\mathbf{G}_a \,\subset U^* $
of the Galois group $U^* $.

\medskip
 Connes and Marcolli  further developed  the analogy between the category
of equisingular flat connections
and that of mixed Tate motives\endnote{
See Yves Andr\'e:   Une introduction aux motifs (motifs purs, motifs mixtes, périodes) [An introduction to motives (pure motives, mixed motives, periods)], Panoramas et Synthèses  17. Société Mathématique de France, Paris, 2004,   for the 
important nuance between
pure and
mixed motives.}. It is known, in particular,
that the motivic Galois group
  of mixed Tate motives over the
 scheme $S_4={\rm Spec}(\cR) $
associated with the fourth roots of  unity 
(so that $\cR $ is the ring $\Z[i][\frac{1}{2}]$)
 is (non-canonically)
isomorphic to the group $U^*$.

\medskip
 All these results show that the divergences
of quantum field theory indicate, in fact, the presence of symmetries
of Galois nature and, far from being 
imperfections of physics, no doubt reveal the subtlety of
 the geometry
which governs spacetime, once the dimensional regularization is 
taken into account.

 \newpage
\theendnotes
\setcounter{endnote}{0}

\chapter{Geometry according to Riemann}\label{ChapRiem}

\label{Riemann}

\begin{quote}

{\it ``The question of the validity of the hypotheses of geometry in the infinitely small is
bound up with the question of the ground of the metric relations of space. In this last
question, which we may still regard as belonging to the doctrine of space, is found the
application of the remark made above; that in a discrete manifoldness, the ground of its
metric relations is given in the notion of it, while in a continuous manifoldness, this ground
must come from outside. Either therefore the reality which underlies space must form
a discrete manifoldness, or we must seek the ground of its metric relations outside it, in
binding forces which act upon it."} \\
― Riemann, Habilitation Lecture, 1854

\end{quote}

The goal of this chapter is to show the incredible vision of Riemann and the care with which he established the foundations of his geometry, while leaving room for the further developments  entailed by the discovery of the quantum. Indeed, as we shall see later in the book, it is the quantum reformulation of the binding forces through the Dirac operator which opens the new world of noncommutative geometry and its strong relations with our  current  knowledge of the fine structure of space through the standard  model of particle physics.  
Working in  the middle of  the 19th century,  Riemann  could have  no  clues of  elementary particles, quantum mechanics,  the theory of relativity, or quantum gravity.   Nevertheless it is quite fascinating to see where  his  philosophical considerations, supported by precise abstract mathematical reasoning  and  an  open  mind,   led  him.     

\section*{}

In the middle of the 19th century, mathematical ideas of {\it space}  and {\it geometry}  went through the most radical  change   since the time of Euclid. The person  who brought this dramatic  shift  to the subject was the young  German mathematician  Bernhard Riemann (1826-1866). In this chapter we shall take a close look at Riemann's modern ideas on geometry and their  roots in  ideas advanced by 
Carl Friedrich Gauss  a few decades earlier. Riemann presented his revolutionary ideas on geometry in the course of one single  lecture in June 1854 at the University of G\"{o}ttingen,  and that is where we should  start our story of modern geometry.

\medskip 

Riemann, who was only 27 years old at the time of his lecture, struggled throughout his life with poor health, family tragedy, and periods of emotional strain. Yet he rose against all odds and on June 10, 1854,  delivered   his   Habilitationsvortrag (Habilitation Lecture)  in front of the  faculty  of  G\"{o}ttingen University in Germany. By tradition,  habilitation lectures were supposed  to be understandable by all faculty and not just by those in mathematical  or physical sciences. This forced Riemann to adopt a  non-technical tone throughout most of his lecture.  Yet he gave many details of his new theory to convince the experts of the depth  and soundness of his ideas.  In his lecture Riemann  broke away from the rigid axiomatic approach of his predecessors  and chose, in fact created,  a  {\it differential geometric}  foundation  for 
 geometry in a very broad sense and in {\it all dimensions}.  In this regard he could only rely on the newly  developed intrinsic differential geometry of surfaces, specifically  the celebrated {\it Theorema Egregium} ({\it Remarkable Theorem}) of 1827 due to his  doctoral advisor, the eminent  German mathematician Carl Friedrich Gauss.   Gauss had discovered that the {\it Gaussian curvature} of surfaces embedded in space   can be defined solely in terms of the so-called {\it line elements} of the surface, that is, in terms of  metric relations which have an intrinsic meaning for the surface itself independent of its ambient space. The usually aloof  and reserved Gauss was so much in awe of his discovery that he chose to call  his theorem  the remarkable theorem.  In the hands of Riemann this result of Gauss  provided a key clue toward  developing his grand  notions of space, geometry, metric,  and curvature in a very general sense.   The Habilitation Lecture of Riemann is among the deepest and most far-reaching pieces of mathematics ever written. And that is how modern geometry was born. 
 
  \medskip 
    In his short life of only 39 years,  Riemann wrote     two papers on differential geometry. In addition to  his Habilitation Lecture, which was  published posthumously in 1868, he wrote a second seminal paper in 1861, usually referred  to as the {\it Parisian paper} or {\it Commentatio paper}.  In this paper,   in the course of offering his solution to  a prize problem on the distribution of heat posed by the Paris  Academy,   he again dealt with differential geometry  of  a general curved space and in particular  gave an  expression for  its curvature in a general coordinate system. This was the birth of the  {\it Riemann curvature tensor}. We shall discuss both papers and compare them in detail in this chapter. 
 
 \medskip
 
 Our goal in this chapter is to give a brief sketch of the novel  ideas and methods
 introduced  by Riemann in his Habilitation Lecture and  the  Parisian paper of 1861.  The Habilitation Lecture, given its intended audience,   turned out to be  an extremely rich    text with just one displayed  mathematical formula. He deliberately refrained  from writing formulas and chose instead to explain his ideas in plain terms.  In his  lecture Riemann introduced many new notions for the first time and  stated a whole array of key results of  his new geometry.  It took mathematicians at least fifty years  to clearly define all the  notions that Riemann intuitively defined  and to work out the details of proofs of his statements.  This wouldn't have been possible without  the development  of the modern language of mathematics, to which Riemann himself contributed immensely. 
 
 \medskip

At the beginning of his lecture, Riemann   mentions that the efforts of geometers to understand the true geometry of space have been made in the dark.\footnote{This is an indirect reference to the 19th-century investigations surrounding non-Euclidean geometry and the status of Euclid's  parallel postulate.} He contends that   one must first develop a notion of  $n$-dimensional manifold, of which space, a three-dimensional manifold, is a special case,  with a general line element as the  foundation  for the geometry of space.  He sees his work as filling this gap. He   also sees  his contributions    to geometry as providing the necessary mathematical framework for   investigations into the laws of nature, as far as  they might depend on the nature of space and geometry.
  Riemann was remarkably prescient in this regard. As we shall see later in this chapter,  his new  ideas of space and geometry played an essential role in  Einstein's general theory of relativity and in modern  gauge theories of elementary  particle physics,  theories that were developed more than  fifty years after Riemann delivered his lecture. This {\it geometrization of physics}, predicted by Riemann and started in earnest by Einstein,  is exactly the reason for our  interest  in Riemann's story. Moreover Riemann was sufficiently careful in his writings so that the new input coming from the discovery of the quantum fits perfectly, through the formalism of noncommutative geometry, with his philosophical intuition on the key role of the line element.

\medskip

%Riemann's  new idea     that the true geometry of space can only be discovered through experiment,  is clearly stated towards the end of his %lecture: 

%\begin{quotation} 
%\noindent {\it ``A decision upon these questions can be found only by starting from the structure of phenomena that has
%been approved in experience hitherto, for which Newton laid the foundation, and by modifying this structure gradually under the compulsion %of facts which it cannot explain.''}  
%\end{quotation}

 As for his sources, Riemann  mentions only Gauss and a  now forgotten philosopher, Johann Friedrich Herbart (1776-1841):

\begin{quote}{\it ``As I now attempt to solve the  first of these problems, the development of the concept of multiply extended magnitudes, I believe I may claim an indulgent assessment all the more, as I am little practiced in such philosophical works, where the difficulties lie more in the concepts than in the construction. Apart from a few very brief hints that  Privy Councillor Gauss has provided in his  second memoir  on Biquadratic Residues, in the  G\"ottingische gelehrte  Anzeigen, and in his Jubilee paper on this subject, and a few philosophical investigations by Herbart, I could not make use of any prior works."} (our translation)
\end{quote}
 
 Riemann's intellectual debt to Gauss is clear.  In  his  lecture  he names Gauss as his only mathematical source, and Gauss's 1827 paper
{\it  Disquisitiones Generales Circa Superficies Curvas} (General Investigations of Curved Surfaces) as the work he builds on. But why, of all philosophers, did he choose to cite only Herbart and not, for example,   Immanuel Kant (1724-1804)? After all, it was Kant who famously declared that the axioms of Euclidean geometry are synthetic a priori knowledge, whose validity, like that of the laws of logic, is indisputable. Riemann seems to have been strongly influenced by Herbart's teachings on epistemology and the philosophy of education in science, more than by his ideas on space or geometry, whatever they might have been.   As for Kant, certainly Riemann's (and Gauss's) ideas were  so much against Kant's  philosophy of space and geometry that any public statement on the part of Riemann, given the immense popularity of Kant's ideas at the time,  would have been regarded as controversial. As a result, the introverted   and  conservative Riemann 
chose not to take a stance  against  Kant's views on geometry and let his text speak for itself. 

 \medskip

To summarize,  let us say that apart from    ongoing  investigations    on the possibility of a non-Euclidean geometry, Riemann's  true inspirations   came from   Gauss's Theorema Egregium  in   his theory of surfaces  and  his     new idea of {\it intrinsic geometry}.

\section{On the shoulders of Gauss}
\label{Gausss}
\begin{quotation}
\noindent {\it ``I am usually in the reading room by nine in the morning, to read two papers of Gauss that are not available anywhere else.
I have looked fruitlessly for a long time in the catalogue of the royal library for another paper of Gauss, which won the Copenhagen prize and finally first got it from Dr. Galle of the observatory''.}\\ 
― Bernhard Riemann, letter to his father\endnote{From a letter of Riemann to his father,
dated March 30, 1849, written in Berlin, where he was a visiting student on leave from G\"{o}ttingen [adapted from the translation of R. Gallagher and M. Weissbach, The Riemann letters at the Prussian cultural archive,
mimeographed notes, 1981]. }
\end{quotation}

Johann Carl Friedrich Gauss (1777-1855) stands as a towering figure in mathematics, universally revered for his unparalleled genius and groundbreaking contributions. Gauss's influence extends across numerous scientific disciplines, earning him the title ``Prince of Mathematicians." His name is immortalized in Maxwell's electrodynamics, where two of the four fundamental laws are named in his honor, reflecting his profound impact on physics. 
From 1807 until his death on February 23, 1855, Gauss served as the director of the Göttingen Observatory, a position through which he made significant contributions to astronomy and celestial mechanics. His multidisciplinary brilliance shaped the foundations of many fields, including number theory, celestial mechanics, mathematical statistics, numerical approximations, differential geometry, potential theory, electromagnetism, geodesy, and cartography. Few scientists in history have matched the breadth and depth of his insights.
In this chapter, we focus specifically on Gauss's seminal contributions to the differential geometry of surfaces, an area where his insights laid the groundwork for profound advances in both mathematics and theoretical physics.

\medskip

Gauss published two groundbreaking papers on the differential geometry of surfaces in 1825 and 1827, both of which became cornerstones of modern geometry. The first paper, addressing the existence of locally conformally flat coordinate systems on general surfaces—known today as {\it isothermal coordinates}—was written in response to a prize problem posed by the Danish Academy of Sciences in 1822. This is the ``Copenhagen prize paper"  mentioned  by Riemann in his letter to his father, as we cited earlier. Gauss's general and complete solution to this problem not only won the prize but also played a major  role in Riemann's development of the theory of Riemann surfaces. The existence of isothermal coordinates can be viewed as a {\it local uniformization theorem}  for Riemann surfaces. Its global counterpart, however, would only be proven much later in 1907, independently by Poincaré and Koebe. We will return to a brief discussion of this influential paper later in this section.

\medskip

The second paper, presented in 1827 and printed in 1828, is far broader in scope and significance. It laid the foundation for the {\it intrinsic differential geometry of surfaces}  by introducing key ideas such as the Gaussian curvature and exploring the intrinsic properties of surfaces independent of their embedding in space. This paper, titled  {\it Disquisitiones Generales circa Superficies Curvas}  (General Investigations of Curved Surfaces), profoundly influenced Riemann’s general theory of space, as outlined in his Habilitation Lecture. To fully appreciate its depth and enduring impact, we begin this section by exploring this seminal work of Gauss.

\medskip 

Gauss's deep interest in geometry was fueled not only by  purely mathematical questions—such as the foundations of Euclidean geometry, the parallel postulate, and the possibility of non-Euclidean geometry—but also by his direct involvement in practical applications like land surveys, geodesy, and mapmaking. The first measurements of the geodetic survey of the Kingdom of Hanover were made in 1818, and in 1820 King George IV, as King of Hanover, ordered Gauss to carry out the survey. From 1821 to 1825 Gauss spent his summers in the field, traveling on horseback through remote regions, supervising measurements, and conducting precise observations. A decree of 1828 extended the triangulation to the whole kingdom; this work, done by officers under his direction, was finished in 1844. 
To enhance the accuracy of his work, Gauss invented the heliotrope, a device that used a mirror to reflect sunlight over long distances, enabling precise positioning and measurements. This innovative tool significantly improved the accuracy of geodetic surveys and became a standard instrument in geodesy. His extensive engagement in this triangulation project also provided valuable insights and practical experience, culminating in his influential book on geodesy, published in two volumes between 1844 and 1847. His survey work not only addressed practical geodetic problems but also laid the groundwork for the mathematical study of surfaces and curvature, connecting his practical endeavors with his revolutionary contributions to differential geometry.

\begin{figure}[H]
\begin{center}
\includegraphics[scale=1.2]{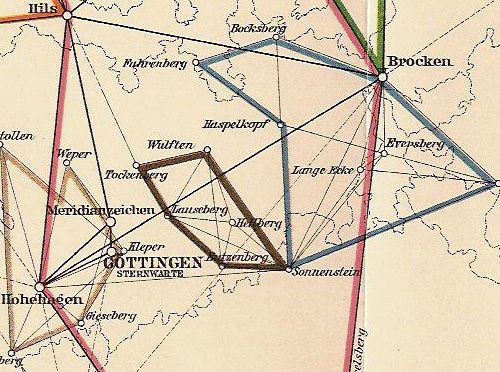}
\end{center}
\caption{Triangulation of Hanover carried out under Gauss's supervision between 1821 and 1844. The pink lines are part of the Hauptsystem (main system) laid out by Gauss in 1821-1825. Collected Works, Volume 9, p. 347. Tony Phillips, The Mathematics of Surveying, AMS Feature Column, May 2008.}
\end{figure}

\begin{figure}[H]
\begin{center}
\includegraphics[scale=0.8]{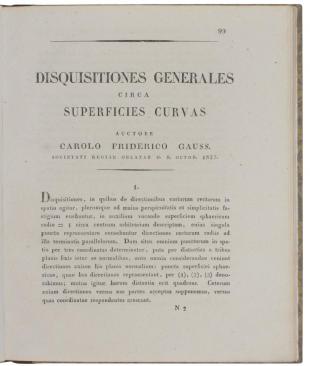}
\end{center}
\caption{First edition of Gauss's  Disquisitiones Generales Circa Superficies Curvas (General Investigations of Curved Surfaces), 1828.}
\end{figure}

Let us now describe some of the key concepts  and results introduced  by Gauss in  his seminal   paper of 1827,  
  {\it  Disquisitiones Generales Circa Superficies Curvas} (General Investigations of Curved Surfaces). For Gauss, a surface $\Sigma$  is  what we  now call a two-dimensional smooth submanifold  of the Euclidean space  $\mathbb{R}^3$. By definition, it is  locally parametrizable by a map 
$$(u, v) \mapsto X(u, v)= (x(u, v), y(u, v), z(u, v)).$$  Gauss was  of course quite aware of the fact that there is nothing unique about  these local parametrizations and that his geometrical  constructions should be independent of the choice of parametrization.  Now one can measure lengths of curves on this surface as one would measure the length of any  curve in space. The {\it first fundamental form}, according to Gauss,  is the expression  
$$ ds^2=E du^2 + 2 F du dv + G dv^2,$$
 where
$$ E(u, v)=  X_u \cdot X_u,  \, \, \, F(u, v) =  X_u \cdot X_v, \,\,  \, G (u, v)=  X_v\cdot X_v,$$  
 $X_u,  X_v$ are partial derivatives of $X$ and the scalar product  of vectors $X_u$ and $X_v$ is denoted $X_u\cdot X_v$.  In Riemann's scheme,  this is just the expression of the induced Riemannian metric from the ambient Euclidean space,  in the  local coordinate chart $X$.

 \medskip

Now,   the  field of unit normal vectors to $\Sigma$     defines a map 
$$N: \Sigma \to \mathbb{S}^2$$ from the surface to  the unit sphere. This is the famous {\it Gauss map}, which is by itself a major invention since in essence this is the first example of a classifying map in the theory of {\it characteristic classes} in algebraic topology. In fact it classifies the tangent bundle of the surface $\Sigma$.\endnote{For example, years later, in the 1940s,  Pontryagin used the same idea to define a map from an embedded $k$-dimensional submanifold of $\mathbb{R}^n$ to the Grassmannian of $k$-planes in $\mathbb{R}^n$ to define the characteristic classes named after him. In the hands of Chern, Weil and others the classifying map became one of the main tools to define characteristic classes of vector bundles and principal bundles in general.} This map depends on the choice of an orientation for the surface, but the end result, the curvature,  will be independent of this choice. 
Intuitively,  the Gaussian curvature $K(p)$  at a point $p$ on the surface  is defined as the limit of the ratio of the signed area of the image $N(D)$ 
of a small neighborhood $D$  around $p$ to the  area of this neighborhood as it  shrinks to $p$:  
\begin{equation}K(p)= \lim_{D\to p}\frac{ \text{Area} (N (D))}{\text{Area} (D)}. \label{Gauss1}
\end{equation}

The differential of the Gauss map at a point  $p \in \Sigma $ is a linear map
\[
dN_p : T_p \Sigma \to T_{N(p)}\mathbb{S}^2
\]
Since \( T_{N(p)}\mathbb{S}^2 \subset \mathbb{R}^3 \) is perpendicular to \( N(p) \), it is naturally isomorphic to \( T_p \Sigma  \). Therefore, we can view
\[
dN_p : T_p \Sigma \to T_p \Sigma
\]
as a linear operator on the tangent space. This operator $S= dN_p$ is called the shape operator or the Weingarten map.
It  is selfadjoint with real eigenvalues  $k_1$ and $k_2$. These two numbers were already defined much earlier by Euler in 1760 in purely geometric terms and were called the {\it  principal curvatures}. The limit \eqref{Gauss1} is the determinant of $dN_p$, the product of its eigenvalues. Thus the {\it Gaussian curvature} is simply the product of the two principal curvatures of Euler:
$$K(p)= k_1 k_2.$$

\begin{figure}[H]
\begin{center}
\includegraphics[scale=0.2]{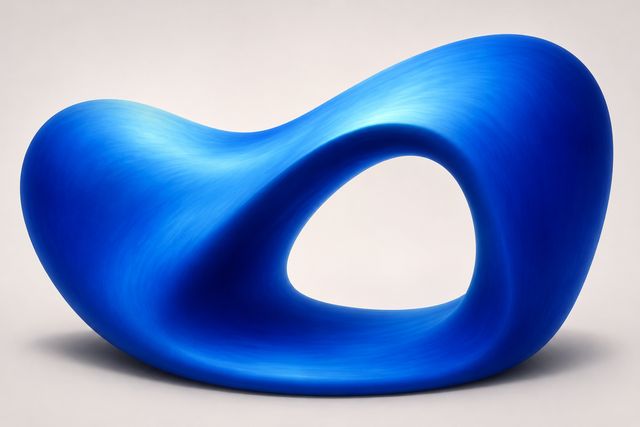}
\end{center}
\caption{A surface with  positive and negative Gaussian curvature.}
\end{figure}

As a simple example,  the reader can easily verify that the Gaussian curvature of a sphere of radius $R$ is $\frac{1}{R^2}$, and that of a flat plane or a cylinder is zero.  
 For another example, let us take a surface with  a conformally   flat metric, that is, a metric   where $E=G$ and $F=0$. Let us write the metric as 
$$e^{2h} (du^2+ dv^2).$$ 
   The Gaussian  curvature $K$ can be shown to be given  by 
$$ K= - e^{-2 h}{\Delta h},$$
where $\Delta = \partial_u^2 + \partial_v^2$ is the   Laplace operator.

  \medskip

Now if we deform a surface in space in   such a way   that distances are preserved,  that is, without  shrinking  or stretching, we say we are deforming the surface {\it isometrically}. From  Gauss's original definition, it is not evident  at all that the curvature of a  surface won't change under isometric deformations. 
Yet in his  paper Gauss  shows that this is indeed the case.   He glorified this result       by calling  it  {\it Theorema Egregium (Remarkable Theorem)}. 
Here is how Gauss formulated  his  Theorema Egregium:\endnote{The quotations of Gauss in this section follow the translation of J. C. Morehead and A. M. Hiltebeitel, {\it General Investigations of Curved Surfaces of 1827 and 1825}, Princeton University Library, Princeton, 1902.}
\begin{quotation}
\noindent {\it ``Thus the formula of the preceding article leads of itself to the remarkable Theorem. If a curved surface is developed upon any other surface whatever, the measure of curvature in each point remains unchanged.''}
\end{quotation}

Why  is  this result  surprising? The reason is that to define his measure of curvature,  Gauss had used the fact that his surface was part of an ambient Euclidean three-dimensional space and had relied on constructions  like defining  a unit normal vector field to the surface (the Gauss map)  which  clearly depends on the embedding of the surface in an {\it extrinsic}  ambient space. Thus it is not clear at all that if we  deform the surface in space isometrically,  the  Gaussian curvature won't be affected. Yet  this   is exactly what  was  proved by Gauss  in his Theorema Egregium. An immediate corollary is that one cannot  map even a small portion of the sphere to a  plane in such a way that distances are preserved,  for the simple reason that a sphere is curved and has a (constant) positive curvature while a plane is flat and has curvature zero. Of course this particular corollary can be proved by other means too and perhaps was even known to the Greeks.

 \medskip

 It  is indeed quite remarkable that a quantity like the Gaussian curvature $K$, which  is originally defined using  objects situated outside of the surface, turns out to be completely expressible in terms of the metric coefficients $E, F, G$ and their partial derivatives up to order two. Note that the principal curvatures $k_1$ and $k_2$, originally defined by Euler,  and  the {\it mean curvature} $k_1+k_2$ are  not isometry  invariant. To see this,  you can just compare a cylinder with a plane. 
In more technical terms, Theorema Egregium shows that   surfaces embedded in  three-dimensional Euclidean space have an {\it intrinsic geometry}, in particular an {\it intrinsic curvature}   which is an isometry invariant and  can be  defined, in a coordinate system,  via their  
 first fundamental form 
$$ ds^2=E dp^2 + 2 F dp dq + G dq^2. $$

  \medskip

 It is as though creatures living on a  surface can measure its curvature intrinsically just by knowing  lengths of curves on the surface!  They don't need to leave the surface and look from outside to measure its curvature. Just how Gauss could guess this result is not clear at all from his paper. His  proof is a tour de force of hard calculations at the end of which  his  remarkable theorem appears almost from nowhere.   This result was   Riemann's point of departure.

\medskip 

\begin{figure}[H]
\begin{center}
\includegraphics[scale=0.23]{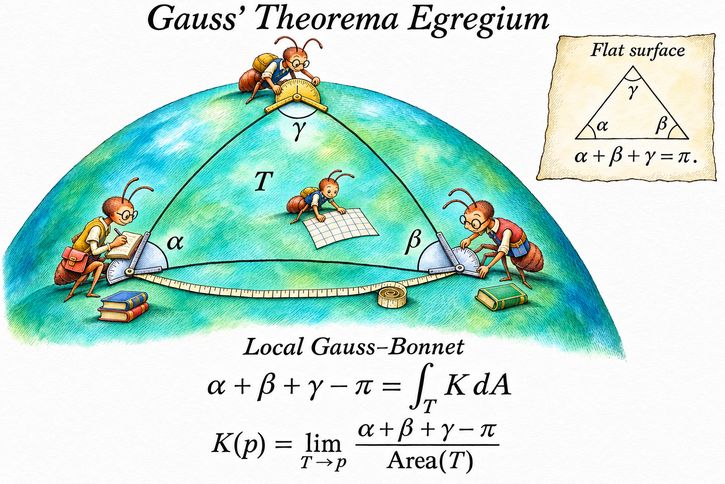}
\end{center}
\caption{Ants living on  a surface can measure its curvature without leaving the surface.}
\end{figure}

Almost thirty years after the original work of Gauss,  the possibility of defining curvature for  surfaces solely in terms of quadratic expressions like 
 $Edu^2 +2Fdu dv +G dv^2$, independently of an ambient space,   must have triggered Riemann's imagination tremendously.
 As we said before, the first fundamental form in more modern language    is just the expression of the  induced Riemannian metric on the surface in a local coordinate system.  As we shall see, in the hands of Riemann, Theorema Egregium  opened the way for the idea of intrinsic geometry of spaces in general. Riemann found that not just surfaces  but higher-dimensional  manifolds, first defined by him in fact,  in general can   have  an intrinsic geometry defined solely by metric relations within the space itself,  independent of any ambient space. We shall return to this point later in this chapter when we  analyze  the work of Riemann in detail, but for now let us continue with other contributions of Gauss to the geometry of surfaces.

 \medskip

Besides   his  {\it Theorema Egregium}, Gauss proved at least two other major results in the differential geometry of surfaces, which  we  recall next. These results played a big role  in  shaping Riemann's thinking in his Habilitation Lecture and  in his work on the theory of  Riemann  surfaces.  The first result   is the  {\it local Gauss-Bonnet theorem},  which appeared     in  Gauss's 1827 paper.  Given a geodesic triangle $\Delta$ on a surface, he  showed that its 
{\it ``curvatura integra''}  is given by its  {\it angular   excess}:
\begin{equation} \label{LGB}   \int_{\Delta} K dA = \alpha + \beta +\gamma -\pi,
\end{equation}
where $\alpha$, $\beta$, $\gamma$ are the angles of $\Delta$, $K$ is the Gauss curvature and $dA$ is the area form on the surface defined by its induced metric. 
Now  the reader will notice that this is a vast generalization of the results of Euclid, Girard and Lambert in Euclidean, spherical and hyperbolic geometry, respectively:
$$ \text{Euclid} \quad \quad \quad \quad \quad \quad  \alpha + \beta +\gamma -\pi=0$$
 $$ \text{Girard} \quad \quad \quad  \alpha + \beta +\gamma -\pi= \text{Area}(\Delta)$$
 $$ \text{Lambert} \quad \quad \quad  \alpha + \beta +\gamma -\pi= - \text{Area}(\Delta)$$
   They correspond to surfaces  of constant curvature $0$, $1$ and $-1$,
respectively.  The  Gauss  formula \eqref{LGB}   is closely related to his Theorema Egregium in the sense that it also shows that the Gauss curvature $K$ is an intrinsic invariant, as it can be measured by dividing the angular  excess of 
a small geodesic  triangle $\Delta$  by its area and taking the  limit as $\Delta $  approaches
 a point $p$: 
$$K(p)= \lim_{\Delta \to p}\frac{ \alpha + \beta +\gamma -\pi}{\text{Area} (\Delta)}.$$

 \medskip

The local Gauss-Bonnet theorem  \eqref{LGB}  has a remarkable topological consequence, known as the {\it Gauss-Bonnet theorem}: given a  closed oriented surface  $\Sigma$ equipped with a Riemannian metric, we have 
\begin{equation} \label{GGB} \chi (\Sigma)= \frac{1}{2 \pi} \int KdA,
\end{equation}
where $\chi (\Sigma)$ is the Euler characteristic of $\Sigma$. This result,  proved by neither Gauss  nor  Bonnet,  follows easily from the local Gauss-Bonnet theorem \eqref{LGB}.  One amazing feature of this formula is that its  left-hand side is purely topological and does not change under continuous deformations of the surface or change of its metric,  while the integrand on the right-hand side     depends on  the  choice of a  metric.   To prove this theorem we  proceed as follows.  We can triangulate the surface by small geodesic triangles. By Euler's theorem, extended to surfaces of any genus, $V-E+F$ does not depend on the triangulation and equals the Euler characteristic, so
$$  \chi (\Sigma) = V-E+F,$$
where $V, E,$  and $F$  are  the numbers  of vertices, edges,  and faces of the triangulation, respectively.  
Now we can use the local Gauss-Bonnet formula \eqref{LGB} for each triangle  and add  them all to obtain \eqref{GGB}.

\begin{figure}[H]
\begin{center}
\includegraphics[scale=0.2]{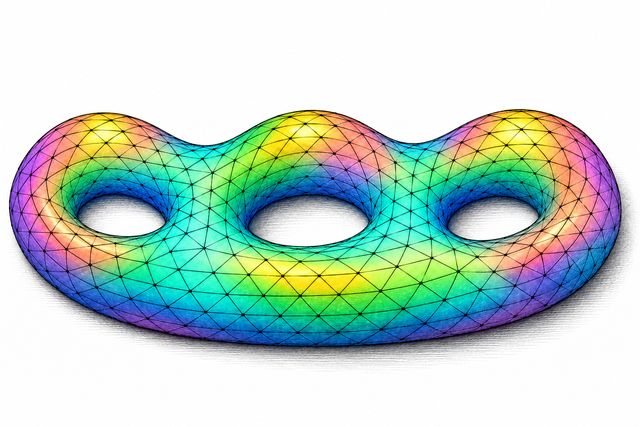}\\
\end{center}
\caption{A triangulated surface.}
\end{figure}

For a closed surface in $\mathbb{R}^3$ with its induced metric, the topological invariance of the {\it curvatura integra} can also be  seen as follows. From the original definition of Gauss curvature \eqref{Gauss1}, we have 
$$ \frac{1}{4 \pi} \int_{\Sigma} K dA= \text{deg}  (N),$$
where $N$ is the Gauss map,  and $\text{deg}  (N)$ its degree. 
Now the degree of a map is a topological invariant, which shows that   the left-hand side, the {\it curvatura integra},     is also a topological invariant. One can then give a proof of the Gauss-Bonnet theorem by showing that the degree of the Gauss map is equal to half the Euler characteristic.

\begin{figure}[H]
\begin{center}
\includegraphics[scale=0.1]{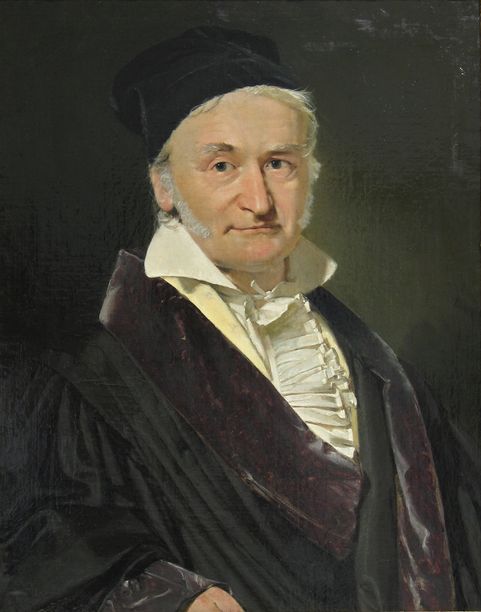}\\
\end{center}
\caption{Portrait of  Gauss by  Christian Albrecht Jensen (1840).}
\end{figure}

Gauss,  in the   summary  of  his Disquisitiones paper,   explained his new ideas on    intrinsic  versus extrinsic geometry as follows: 

\begin{quote}

 {\it  ``These theorems lead to the consideration of the theory of curved surfaces from a new point of view, where a wide and still wholly uncultivated field is open to investigation. If we consider surfaces not as boundaries of bodies, but as bodies of which one dimension vanishes, and if at the same time we conceive them as flexible but not extensible, we see that two essentially different relations must be distinguished, namely, on the one hand, those that presuppose a definite form of the surface in space; on the other hand, those that are independent of the various forms which the surface may assume. This discussion is concerned with the latter. In accordance with what has been said, the measure of curvature belongs to this case. But it is easily seen that the consideration of figures constructed upon the surface, their angles, their areas and their integral curvatures, the joining of the points by means of shortest lines, and the like, also belong to this case. All such investigations must start from this, that the very nature of the curved surface is given by means of the expression of any linear element in the form  $\sqrt{Edp^2+2F dp\cdot dq+ Gdq^2}.$''}
\end{quote}

Gauss  clearly  separates  extrinsic geometry, that is, those properties of a surface that depend on being part of a 
larger higher-dimensional  ambient space, from  intrinsic geometry. He sees his results as the  beginning of an  intrinsic geometry. But to have a truly intrinsic geometry, what was still missing at the time of Gauss was a suitable language to describe abstract spaces that are not a priori part of a Euclidean space. A  new language that would also allow  one  to treat geometry in all dimensions. This  was  a tall order and was done   by Riemann in his Habilitation Lecture.

\medskip  
Finally, let us discuss  another  major result of Gauss in the geometry of surfaces.  We can loosely call this  a   local uniformization theorem. It  was proved  by him  before his Disquisitiones paper. As we saw earlier, an easy  consequence of the {\it Theorema Egregium}   is that we cannot lay out  even a small portion of  a spherical surface  on  a  plane  in   such a way that distances are preserved. After a rescaling, this would have been  a mapmakers' ideal map,  which  perhaps even  the Greeks   knew was   impossible.  Among various other alternatives, an attractive ``second-best option'' would be to make a map that would preserve angles. These maps are  known as {\it conformal} maps. Stereographic projections as well as Mercator  and many other maps are conformal. But there was a problem. By the mid-18th century it was discovered that the earth  is after all not quite spherical  and is oblate.  So a natural question was  whether a general surface can be locally and  conformally  represented on a plane. Lagrange had already solved this problem positively  in 1779 for surfaces of revolution\endnote{J. L. Lagrange, {\it Sur la construction des cartes g\'eographiques}. Nouveaux m\'emoires de l'Acad\'emie royale des sciences et belles-lettres de Berlin: 161-210, 1779.}, but the general question remained open. As you can see,  this is a problem in cartography.

 \medskip

And this brings us to the first breakthrough paper of Gauss  on   the geometry   of surfaces.  In 1821 the Royal Danish Academy of Sciences and Letters in Copenhagen announced  the above-mentioned  problem as the subject of a prize competition.  There were no successful contenders, even when the question was renewed in 1822, until Gauss stepped in with his marvelous paper   
{\it ``Allgemeine Aufl\"{o}sung der Aufgabe: Die Theile einer gegebnen Fl\"{a}che auf einer andern gegebnen Fl\"{a}che so abzubilden, dass die Abbildung dem Abgebildeten in den kleinsten Theilen \"{a}hnlich wird'',}\footnote{{\it ``General solution of the problem: to represent the parts of a given surface on another given surface, so that the smallest parts of the representation shall be similar to the corresponding parts of the surface represented. Answer to the Prize Question proposed by the Royal Society of Sciences at Copenhagen."}  } which won the prize in 1823 and was published in 1825 in Schumacher's {\it Astronomische Abhandlungen}. 

  \medskip
 
 In solving this problem he introduced novel complex analytic techniques in the geometry of surfaces with long-lasting impact on the development of differential geometry  and Riemann surface theory, starting with  Riemann's work.   
   Gauss  solved the problem in complete generality, assuming the metric coefficients $E, F, G$ are real analytic functions.  Here is Gauss's argument. 
   He starts by writing the metric in the form 
$$  Edx^2 + 2F dx dy + G dy^2 = \frac{1}{E}\omega \bar{\omega},$$
where
 $$\omega =  Edx + (F + i \sqrt{EG-F^2}) dy  $$ is a  complex-valued 1-form with  analytic coefficients. Now  any  smooth real 1-form, say $P dx +Qdy$,   in the plane has a local  integrating factor around any point where at least one of $P$ or $Q$ does not vanish. That is, there are smooth functions $f$ and $g$ in the vicinity of the  point such that 
 $$ Pdx +Q dy = f dg,$$
 where $dg:= g_x dx + g_y dy$. We should notice that this result is not true  in general for 1-forms in higher dimensions $\mathbb{R}^n, n\geq 3$. The geometric reason behind it is that the kernel of a 1-form defines a  codimension one distribution of hyperplanes, which in general need not be integrable in the sense that it need not be  tangent to   a system of codimension one submanifolds. When this is the case we say we have a {\it foliation}.   However,  
 and Gauss correctly assumes this in his proof, an analogous integrability result always holds for holomorphic  1-forms in $\mathbb{C}^2$.  He applies this result locally after complexification.   Gauss does not give a proof of this fact, but  it was clear to him that the original  proof for the real case can be extended to this holomorphic case.  Now our 1-form $\omega$  has real analytic coefficients by  our assumption. So the coefficients can be extended  from $\mathbb{R}^2$ to a small neighborhood in $\mathbb{C}^2$ to obtain a holomorphic 1-form  which we again denote by $\omega$.    Now  we can use 
 the holomorphic integrability result 
  to deduce that there   are holomorphic  functions of two variables,  $f(z, w)$ and $g(z, w)$, such that 
$$\omega =  f \del g,$$
and hence 
$$ \frac{1}{E}\omega \bar{\omega} =  \frac{f \bar{f}}{E} \del g \, \overline{\del g}.$$
Now  let us define functions $u$ and $v$ locally on $\mathbb{R}^2$ by $u+i v = g(x, y)$. One checks that, locally,
the map $(x, y) \mapsto (u(x, y), v(x, y))$  has a non-vanishing Jacobian and defines a local coordinate chart. 
Now it is clear that in the new coordinates $(u, v)$ we have
$$ Edx^2 + 2F dx dy + Gdy^2 = e^h (du^2 + dv^2),$$
for a suitable conformal factor $e^h$.

\medskip 
For this  proof to work it is of course crucial that the metric coefficients 
$E, F, G$  be real analytic functions. The theorem, however, is true  for smooth metrics in general.  But this was proved much 
later in the early 20th century. 
The  coordinates in which the metric is  conformally flat are called  {\it isothermal coordinates}. The reason is the following. One can show that the coordinate functions $u$ and  $v$  are{ \it  harmonic} in the sense that they are in the kernel of the Laplacian $\Delta$ defined by the metric. Now of course harmonic functions are steady-state solutions of the heat equation. Thus we can think of $u$  as  the distribution of temperature, at thermal equilibrium,  on a curved surface.  Then  of course  the level curves of $u$ are isothermal in the sense that the temperature is constant along these curves, and so are those of $v$ for the temperature distribution $v$.  
This  {\it  local uniformization theorem} of Gauss, in its smooth version, easily implies that there is a 1-to-1 correspondence between the set of complex structures inducing the orientation of an oriented smooth surface and the set of Riemannian metrics on the surface up to conformal equivalence. To see  how this local uniformization theorem of Gauss from 1825  evolved and eventually led to  the  uniformization theorem of Poincar\'{e} and Koebe  of 1907,  we recommend the beautiful book of \'Etienne Ghys et al.\endnote{Henri Paul de Saint-Gervais,  {\it Uniformization of Riemann Surfaces: Revisiting a Hundred-Year-Old Theorem}, EMS Heritage of European Mathematics, 2016.}  

 \medskip
 
 Carl Friedrich Gauss  and  Bernhard Riemann  are arguably  the two most influential  geometers of all time,  as 
their work   brought the deepest 
changes in our understanding of geometry and the nature of space prior to the discovery of the theory of relativity  and quantum mechanics. Before moving  on to explain Riemann's work, let us  summarize the main contributions of Gauss  to  geometry we discussed in this section. 
As we indicated earlier, these results  formed   the primary  source for Riemann's Habilitation Lecture.

\begin{itemize}
\item Theorema Egregium.
\item Local Gauss-Bonnet theorem.
\item Local uniformization theorem.
\item A clear  distinction between extrinsic and intrinsic geometry and the need to develop the latter.  

\end{itemize}

  \begin{figure}[H]
\begin{center}
\includegraphics[width=0.95\textwidth]{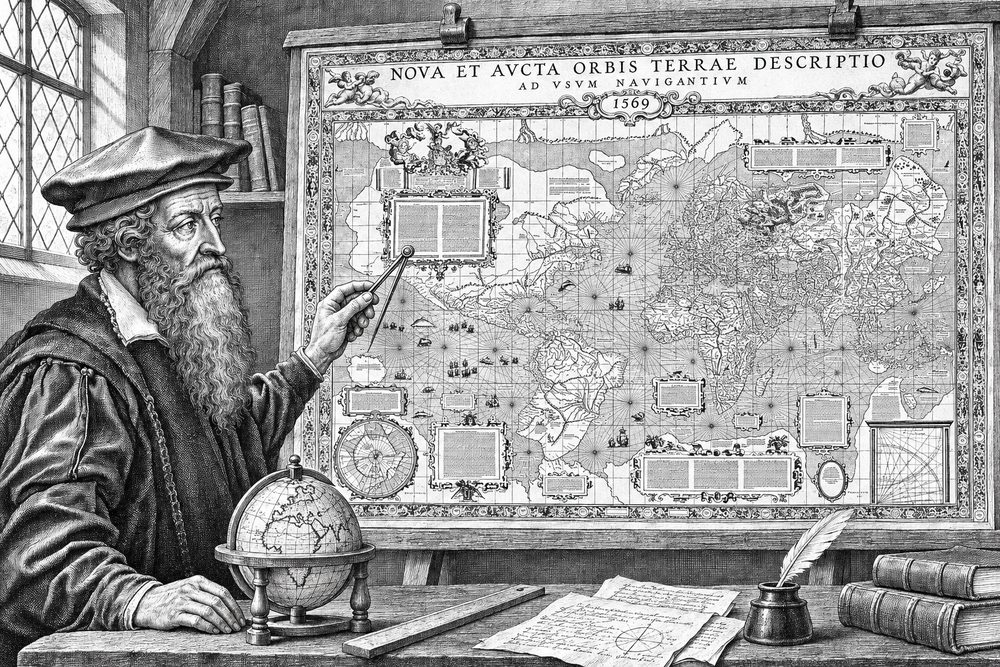}
\end{center}
\caption{An imagined picture of Gerardus Mercator with his world map of 1569. The map introduced the conformal cylindrical projection that bears his name. This projection preserves local angles and represents rhumb lines, or loxodromes, i.e., curves crossing all meridians at a constant angle, as straight lines. This property made it particularly useful for sea navigation, allowing sailors to plot courses of constant bearing with a ruler.}
\end{figure}

\section{Background to Riemann's Habilitation Lecture}
\begin{quotation}
\noindent {\it ``Gauss sat at the lecture, which surpassed all his expectations, in the greatest astonishment, and on the way back from the faculty meeting he spoke to Wilhelm Weber, with the greatest appreciation, and with an excitement rare for him, about the depth of the ideas presented by Riemann.''} \\
― Richard Dedekind\endnote{Richard Dedekind, Bernhard Riemann's Lebenslauf, Bernhard Riemann’s gesammelte mathematische Werke, 1st edition (1876), p. 517, translated by Michael  Spivak in {\it A Comprehensive Introduction to Differential Geometry}, vol. II.}
\end{quotation}

In the German academic tradition, obtaining permission to teach at a university after completing a doctoral thesis required a  candidate  to write a {\it Habilitationsschrift} ({\it Habilitation Thesis}) and deliver a  {\it Habilitationsvortrag}  ({\it Habilitation Lecture}). Upon completing this process, one could attain the title of  Privatdozent, an unsalaried lecturer who was not yet a professor but could earn fees from students attending their lectures. A Habilitation Thesis was expected to present major new results that extended significantly beyond the candidate’s doctoral work.
Riemann submitted his doctoral thesis on the theory of functions of a complex variable in 1851 and his Habilitation Thesis on the representation of functions by trigonometric series at the end of 1853. Both works, by virtue of their depth and originality, would have secured Riemann’s place in the history of mathematics, even if he had produced no further research. On his path to becoming a Privatdozent and eventually a professor—a goal he ardently desired—Riemann was required to present a Habilitation Lecture, addressed to the entire faculty, not just the mathematicians. As per tradition, he had to propose three topics, of which the committee, typically, would select one—usually the first.
Riemann suggested three topics for his Habilitation Lecture. Gauss, choosing for the faculty against custom, selected the third: a topic on the foundations of geometry and the nature of space. This choice was somewhat unexpected, as it appeared to be the subject Riemann was least prepared for. His first proposed topic was  ``Geschichte der Frage über die Darstellbarkeit einer Function durch eine trigonometrische Reihe” (The History of the Question of Representability of a Function as a Trigonometric Series), and the second was  ``Über die Auflösung zweier Gleichungen zweiten Grades mit zwei unbekannten Grössen” (On the Solution of Two Quadratic Equations in Two Unknowns). However, Gauss, who had long been interested in the foundations of geometry and space, seized the opportunity to see what the young and brilliant Riemann could contribute to this deeply philosophical and mathematical question. This decision would ultimately lead to Riemann’s groundbreaking lecture, ``Über die Hypothesen, welche der Geometrie zu Grunde liegen” (On the Hypotheses Which Lie at the Foundations of Geometry), which revolutionized the field and immensely influenced the future of mathematics and physics.

\medskip 

Riemann delivered his  Habilitation Lecture  on June 10, 1854, in Göttingen. This historic  lecture, which laid the groundwork for modern differential geometry, was not published during Riemann's lifetime. It was first published posthumously by Richard Dedekind in `Abhandlungen der Königlichen Gesellschaft der Wissenschaften zu Göttingen', vol. 13, in 1868, and later included in Riemann’s collected works, first released in 1876.
According to Richard Dedekind, a fellow student, close friend, and one of the editors of Riemann's collected works, Gauss was deeply impressed after hearing the lecture, which put him in the greatest astonishment. Gauss, who had long envisioned a fully intrinsic geometry, recognized in Riemann’s lecture the realization of his dream—and much more.\endnote{See:  Bernhard Riemann's gesammelte mathematische Werke, edited by Richard Dedekind  and Heinrich Weber.} Gauss passed away on February 23, 1855, less than a year after the lecture, but he lived long enough to witness his student’s profound advancement of geometry, a field he had cherished and contributed to throughout his life.

\medskip

A couple of weeks  after his Habilitation Lecture, Riemann wrote a letter to his brother in which he sketched  the sequence of events and his circumstances
 while preparing for the lecture.  Indeed, he worked on it for only about five weeks. 

\begin{quotation}
\noindent {\it ``\dots\ About fourteen days after Easter,
after I had finished another task that I could not
very well avoid, I turned eagerly to working out my
examination lecture, and I was finished with it at
Pentecost. It was only through much effort that I
was able to do my colloquium at the same time, so that
I would not have to leave for Quickborn with unfinished
business. Gauss's  state of health has become so poor
lately that it is feared he may die even this year,
and he  felt  too weak to examine me. He then desired that I  wait at least until August for his improvement,
because I could only begin to lecture next semester
anyway. I had already accepted the inevitable, and
then on my repeated requests `to get it off my back'
 he suddenly decided at noon on the Friday after
Pentecost to set up the colloquium for ten thirty on
the next day. And so by one o'clock on Saturday I  was luckily  finished  with it\dots''} (our translation)

\end{quotation}

 \medskip

Riemann's Habilitation Lecture  was in part  in  response to an ongoing debate on the nature of {\it physical space}  and  its geometry, 
in particular the validity of the axioms of Euclidean geometry in the real world. This question was of much interest to Gauss and many other mathematicians and philosophers throughout the 19th century. 
 Riemann,  however, avoided the rigid axiomatic approach of his predecessors and  created   a  {\it differential geometric}  foundation  for 
 geometry in {\it all dimensions}, and with all possible metric relations.  In this regard,  the  intrinsic  differential geometry of surfaces   developed  by   Gauss in his    {\it Disquisitiones generales circa superficies curvas} was Riemann's primary inspiration. We discussed this geometry at some length in the previous section.

\vskip 1cm

\begin{figure}[H]
\begin{center}
\includegraphics[scale=0.4]{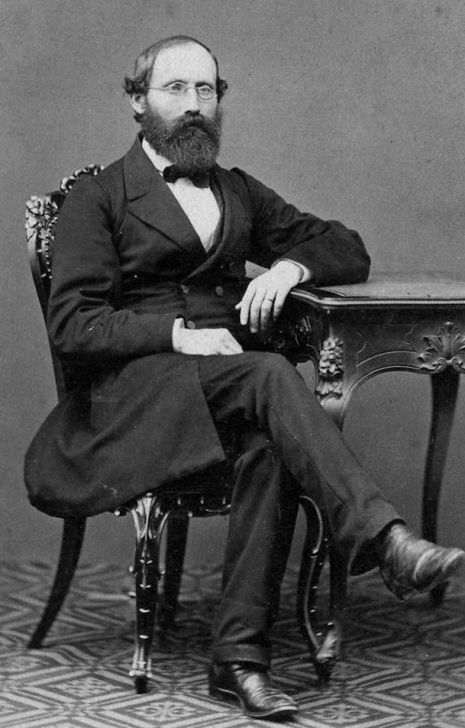}
\end{center}
\caption{Bernhard Riemann circa 1862. Source: Jonathan Gro\ss, Wikimedia Commons.}
\end{figure}

\medskip 
To liberate geometry from its `Euclidean jail' and to imagine spaces of  dimensions higher than three,    Riemann saw it as necessary  to first  create  an abstract  {\it theory 
 of magnitudes}.   Magnitudes  of totally arbitrary nature. Magnitudes  that exist on their own,  of which  {\it space magnitudes}  would  be  a special case.  This theory of magnitudes of Riemann is what eventually came to be called {\it set theory} and  gave a solid foundation  to  all of mathematics.   In the next step he sketched   his notion  of {\it Mannigfaltigkeit}, which Clifford translates as {\it manifoldness}; modern topological or smooth manifolds are special cases of it. Only after these two preliminary steps can one contemplate the nature of measurements on a  manifold,  and its associated geometry. Riemann allows the measuring yardstick, the meter, to change from one  point to another. Thus in Riemann's grand scheme of geometry,  Euclidean and non-Euclidean geometries are only    two very simple examples in a vast and still uncharted sea of  possible geometries.

\medskip

  Riemann's ideas  have permeated  all of geometry.  So much so that modern geometry is to a large extent the geometry of Riemann. Of course, many other new ideas have been added to the  Riemannian paradigm, but the basic structure has withstood the test of time even till now.   Without further ado let us now take a closer look  at Riemann's Habilitation Lecture.

 \medskip

 \medskip

\section{A summary of the  Habilitation Lecture}

\begin{quote}
\noindent {\it ``I still have vivid memories of the extraordinary impression that Riemann's trains of thought made on young mathematicians [when his habilitation lecture was published]. Much of it seemed obscure and hard to understand and yet of unfathomable depth. Today's mathematicians, who have integrated all these things in their way of thinking, still admire the clarity and fertility of the analysis.''}\\
― Felix Klein\endnote{Quoted in:  O. Darrigol,  {The mystery of Riemann’s curvature,} Historia Mathematica, Volume 42, Issue 1, February 2015, Pages 47-83.}
\end{quote}

Riemann's Habilitation Lecture  has a brief introduction and three parts,  with each part divided into short sections. It is an extremely well-written text,  every sentence of which is loaded with meaning and deep thoughts. Following the tradition, Riemann adopted  an expository and non-technical style in his lecture. 
The whole text is only about 15 pages long
with   an extremely high density of novel ideas and precisely formulated  results and claims. Its only displayed formula
$$ \frac{1}{1+ \frac{\alpha}{4} \sum x^2} \sqrt{\sum dx^2} $$
  gives the expression of the metric    of a space of constant curvature in a suitable local coordinate chart. Incidentally this formula  is by no means central to the text;  nevertheless,  as we shall see,  a  lot can be said about  its importance in the history of non-Euclidean geometry. 

\medskip

Part I of Riemann's lecture is entitled  ``Notion of an \( n \)-ply Extended Magnitude.” In this part, Riemann introduces the concept of an \( n \)-dimensional manifold, which he defines using local coordinate charts. For Riemann, it is clear that these charts are merely tools to describe and label different regions of the manifold; they hold no intrinsic importance to the manifold itself. This perspective anticipates the modern understanding that definitions, constructions, and properties of manifolds should be  {\it invariant under changes of coordinates}, emphasizing the intrinsic nature of geometric structures. Although this idea is implicit in Riemann’s work, a full formalization had to wait for the advent of absolute differential calculus by Ricci and Levi-Civita in the late 19th century, as well as the rigorous definition of manifolds by mathematicians like Hermann Weyl and Hassler Whitney in the 20th century.
Additionally, in Part I, Riemann sketched the framework for a theory of space devoid of any specific geometry. In modern terms, this is remarkably broad, encompassing discrete, topological, or smooth manifolds, of any finite or infinite dimension. Riemann’s insight laid the foundation for the abstraction of the notion of space, enabling future generations to develop fields like topology and the study of infinite-dimensional manifolds.

\medskip 
Part II is entitled   ``Measure Relations of Which a Manifoldness of \( n \) Dimensions Is Capable on the Assumption That Lines Have a Length Independent of Position, and Consequently That Every Line May Be Measured by Every Other.” This part forms the technical heart of the lecture, presenting a dense array of statements and ideas, many of which required the work of later mathematicians for their full elaboration and proof.
In this part, Riemann begins by exploring how to define lengths of curves on a manifold. His approach starts with a length function on each tangent space and considers how to extend this to the entire manifold. When the square of the infinitesimal length function is expressed as a quadratic differential, the structure we now call a  {\it Riemannian metric} arises. While Riemann acknowledges the possibility of defining more general metrics, he does not pursue this line of inquiry further. In Riemann’s framework, the  {\it first fundamental form}  introduced by Gauss (which we discussed earlier) is interpreted as a two-dimensional Riemannian metric induced from the ambient space and expressed in a coordinate system.

\medskip 

One of the most profound contributions in this part is Riemann’s definition of the {\it curvature} of a Riemannian metric. He boldly asserts that the curvature fully determines the metric, up to isometry, and outlines a proof. In modern terms, Riemann is claiming that, in general, the sectional curvature determines the metric locally, up to isometry. This groundbreaking idea highlights Riemann’s effort to identify the invariants that completely characterize the metric of a manifold, up to isometry. This is the primary technical problem he aimed to solve in his Habilitation Lecture, and its resolution laid the foundation for much of modern differential geometry.
Due to the significance of these contributions, particularly Riemann’s treatment of curvature, we will examine this part in greater detail later in this chapter. His ideas not only resolved fundamental questions about geometry but also profoundly influenced the development of general relativity and the study of intrinsic geometric properties of spaces.

\medskip

This brings  us to Part III,   which is  the last part of the  lecture, entitled ``Application to Space.''  In this last part Riemann applies  the  concepts and results  developed in Parts I and  II
 to  the {\it problem  of space}. That is,  to the question: what is the true  geometry of the physical space that surrounds  us?  Is it Euclidean as axiomatized in Euclid's {\it Elements}, or is it the newly emerging non-Euclidean geometry that was still in its infancy; or, even more significantly,  is it something totally different? This last  possibility was first pointed out  by no one but Riemann. In a more modern terminology than what was available in Riemann's time, he indicated that one must first grapple with the question of  the topology of the physical space as  a three-dimensional manifold, and  then decide what  its metric and curvature are.  A curvature  which may indeed be non-constant. This new formulation of the problem of space of course needed the full power of the theory he developed in Parts I and II  of his lecture and was totally new for its time. He also indicated that the only way to decide the true geometry of space, as broadly formulated by him, is through experiment. Experiments not on the large-scale structure of space,  but  on   the nature of forces that bind matter at  the smallest distances. As we shall see in detail later on,  this point of view was also quite prophetic.  Riemann's lecture ends    with a remarkable line: 
 \begin{quotation}
 \noindent {\it ``This leads us into the domain of another science, of physic, into which the object of this work does not allow us to go to-day.''}
 \end{quotation}

 \medskip

  As far as the curvature concept is concerned, we must point out that  in his lecture Riemann defines what later came to be called  the {\it sectional curvature}. The {\it Riemann curvature tensor} in a general coordinate system,  on the other hand, appeared  quite indirectly and as a result of a separate investigation in a later paper of his.  This second paper of Riemann,  submitted to the Paris Academy  of Sciences in 1861, was on a problem on conduction of heat, with  the long title  
  
  \begin{quotation}
  \noindent  {\it Commentatio
Mathematica, qua respondere tentatur quaestioni ab Ill\textsuperscript{ma} Academia Parisiensi
propositae: Trouver quel doit \^etre l’\'etat calorifique d’un corps solide homog\`ene ind\'efini pour qu’un syst\`eme de courbes isothermes, \`a un instant donn\'e, restent
isothermes apr\`es un temps quelconque, de telle sorte que la temp\'erature d'un point
puisse s'exprimer en fonction du temps et de deux autres variables ind\'ependantes.}\footnote{ English translation: A mathematical treatise in which an attempt is made to answer the question proposed
by the most illustrious Academy of Paris: To find what must be the thermal
state of an indefinite homogeneous solid body so that a system of isothermal curves,
at a given instant, remain isothermal after an  arbitrary time, in such a way that
the temperature at a point can be expressed in terms of time and of two other
independent variables.}
\end{quotation}

The nature of these two papers and their scopes are quite different. While there are  hardly any formulas in the Habilitation Lecture  except for a few,  the second paper  is filled with  calculations.   In the first paper Riemann lays out  a vast and imaginative program of study of geometry in a very general sense,  with some of its key components clearly defined.  It  took several  generations of mathematicians to fully formalize and cast the ideas and results in this paper in a more  precise form. This  not only led to progress in mathematics,  but  also was of fundamental importance for formulating Einstein's theory of general relativity some sixty years later.  The second paper, usually just referred  to as {\it Commentatio} or the {\it Parisian paper},   however,  is rather  limited in its scope. It was submitted to enter a prize  competition set by the Paris Academy on a specific problem of heat conduction in solid bodies.  Its importance for differential geometry  stems from  the fact that it is the birthplace of the {\it Riemann curvature tensor}  in  a general coordinate system.   In this chapter we shall mostly focus on the first paper, the Habilitation Lecture.  In a later section we shall give a quick review of Riemann's Commentatio paper.

\medskip 

The modern concept of  {\it space}—defined as a  {\it set} of  points  endowed with a  {\it topology}  and, in some cases, additional structure—owes its very existence to the  ideas introduced in Riemann's  Habilitation Lecture. It is difficult to overstate the transformative impact of Riemann’s abstract and general conception of space on the evolution of  mathematics and physics. To achieve this  level of generality, Riemann had to invent   foundational notions that we now call   {\it set,  manifold,  topology, Riemannian metric}, and {\it curvature} in any dimension,  all of which are now cornerstones of modern mathematics.

\medskip 

While the central focus of Riemann’s lecture is the study of  {\it finite-dimensional Riemannian manifolds}, he also demonstrated remarkable foresight by recognizing the significance of infinite-dimensional spaces for the problems of analysis. Among these, he identified spaces of functions—mapping one space to another—as fundamental examples of infinite-dimensional spaces. This profound insight would later inspire the development of functional analysis and the study of Hilbert and Banach spaces. 

\medskip 

Riemann’s abstract framework was not merely theoretical; it served as a powerful tool in his own mathematical work. For instance, it allowed him to conceive of highly abstract  structures such as  {\it moduli spaces of Riemann surfaces}, which play a central role in algebraic geometry and mathematical physics. In retrospect, it also provided a conceptual setting for the {\it Dirichlet principle}, which Riemann had used since his dissertation of 1851 to solve key problems in analysis and potential theory. His visionary ideas opened the door to an entirely new understanding of geometry and space, which continues to shape modern science.

\medskip 

Riemann’s work clearly anticipated  the {\it structural approach} championed by Bourbaki, often regarded as the architect of modern mathematics. This approach starts with {\it sets} as the fundamental building blocks and progressively adds layers of  {\it structure}, tailored to the problem at hand. Riemann’s method of building mathematical frameworks from the ground up, beginning with the most basic elements and systematically introducing structure, is a hallmark of the Bourbaki program. Beginning in the 1950s, this set-theoretic foundation laid by Riemann and Cantor was further expanded by {\it category theory}, born in 1945 with Eilenberg and Mac Lane. This time, the shift was driven primarily by Grothendieck's revolutionary categorical approach to the concept of space, which we will discuss in more detail later in this chapter.

\medskip 

As noted earlier, Riemann concluded his  {\it Habilitation Lecture} with bold speculations on how the forces of nature and the laws of physics might determine the structure of space at very small distances. This forward-thinking perspective naturally leads us to the central theme of this book: the development of {\it Noncommutative Spaces} and the emergence of {\it Noncommutative Geometry}, starting in the 1980s. Once again, the internal demands of mathematics, along with insights from quantum mechanics and particle physics, have necessitated a paradigm shift in our understanding of space and geometry. Communicating this radical transformation, as well as exploring its implications and future directions, is one of our primary motivations for writing this book. In the following sections, we will venture  deeper into Riemann’s \textit{Habilitationsvortrag}, closely examining its main ideas and results.

\medskip 

%As we said before, many foundational ideas of modern mathematics—such as  {\it set theory, space, manifold, %Riemannian geometry, curvature of space, and intrinsic geometry}—trace their origins to Riemann’s \textit{Habilitation %Lecture}. His profound insights not only shaped the mathematics of his time but also provided the conceptual %groundwork for future advancements in both mathematics and physics.
 %For the convenience of the reader, we have reproduced the useful synopsis of the different parts and sections of %Riemann’s lecture, as it appeared in the published text, on the next page.

  %To summarize, let us say that  notions  of modern mathematics like {\it  set, space, manifold, Riemannian geometry,  %curvature of space,   intrinsic geometry, } and many more,    were born   in the Habilitation Lecture of Riemann. 
%In the next  three sections we shall take a closer look and review the main ideas and results of Riemann  in his %Habilitationsvortrag in some detail. 
 %The published text of Riemann's Lecture   ends with a useful synopsis of different parts and sections of the lecture.
 %We have reproduced this  in the next page for the convenience of the reader.

\section{Riemann and the problem   of space}

\begin{quotation}
\noindent {\it ``\dots\ Only the genius of Riemann, solitary and uncomprehended, had already won its way by the middle of last century to a new conception of space, in which it was deprived of its rigidity and its power to take part in physical events recognised as possible.''}\\
― Albert Einstein\endnote{
Albert  Einstein, 
The Problem of Space, Ether, and the Field in Physics, lecture given in Berlin on December 11, 1929; translated by Alan Harris in {\it The World As I See It}, John Lane The Bodley Head, London, 1935.}
\end{quotation}

At the very beginning of his \textit{Habilitation Lecture}, in its introduction, Riemann addresses what he considers the primary reason why previous generations of mathematicians and philosophers left in darkness the connection between the assumptions of geometry:

\begin{quote}
\textit{
    “From Euclid to Legendre (to name the most famous of modern reforming geometers) this darkness was cleared up neither by mathematicians nor by such philosophers as concerned themselves with it. The reason of this is doubtless that the general notion of multiply extended magnitudes (in which space-magnitudes are included) remained entirely unworked. I have in the first place, therefore, set myself the task of constructing the notion of a multiply extended magnitude out of general notions of magnitude. It will follow from this that a multiply extended magnitude is capable of different measure-relations, and consequently that space is only a particular case of a triply extended magnitude.”
}
\end{quote}

With this insight (quoted here in Clifford's translation), Riemann highlights the limitations of the axiomatic approach to geometry, as founded by Euclid, in addressing the fundamental question of space. He argues that the first step toward understanding the true geometry of space is to define a notion that is now called a \textit{set} (which he refers to as \textit{general notions of magnitude}\footnote{\textit{“allgemeinen Gr\"{o}ssenbegriffen”}}) and then to introduce the concept of a \textit{multidimensional manifold}—the modern term for his \textit{multiply extended magnitudes}\footnote{\textit{“mehrfach ausgedehnter Gr\"{o}ssen”}}. These serve as the foundation for understanding the concept of \textit{space}.

\medskip 

Riemann emphasizes that only after defining such notions can one meaningfully discuss different modes of measurement in a manifold and explore various types of geometry. In his framework, geometry is no longer limited to the rigid axiomatic structure laid out by Euclid but is understood as arising from the possible measure relations that can be imposed on a manifold. 
This perspective leads to a far broader variety of geometries, which transcend the reach of the traditional axiomatic method. In fact, Riemann’s work reveals that geometry is not a fixed set of truths but a flexible framework dependent on the properties of the underlying manifold and its measurement structure—a revolutionary idea for its time.

\medskip

In a sharp departure from the long-held dogmas of space and geometry before him, Riemann envisions—and later demonstrates in the course of his lecture—an infinite variety of ways to define measurements on a manifold, including on our physical three-dimensional space. This perspective dramatically transforms the search for the true geometry of space, making it a far richer and more intriguing endeavor. In Riemann’s framework, one must first identify the true three-dimensional manifold representing space devoid of any measure relations, and only then determine the appropriate metric and measure relations. Crucially, Riemann’s view allows for the possibility that space need not be flat, as in Euclidean geometry, 
or of constant curvature, as in hyperbolic or spherical geometry, but can have variable curvature that changes from point to point.
Riemann’s insights  highlight that previous attempts to understand the geometry of space were too narrow, as they overlooked two revolutionary possibilities: the variable \textit{curvature} of space and the potential for a more exotic topology. The geometries of Euclid, with constant zero curvature, and the negatively curved geometries underlying the non-Euclidean theories of Gauss, Bolyai, and Lobachevsky, represent only a small, albeit significant, subset of the broader class of Riemannian geometries. Riemann’s work not only expands the range of possible geometries but also fundamentally redefines the scope of the search for the true geometry of space.

\medskip

The need to consider \textit{general notions of magnitude} (\textit{“allgemeinen Gr\"{o}ssenbegriffen”}) and \textit{multiply extended magnitudes} (\textit{“mehrfach ausgedehnter Gr\"{o}ssen”})—abstract sets and multidimensional manifolds—was also driven by internal developments in mathematics, independent of questions about the nature of physical space. For instance, Riemann’s studies in complex analysis—particularly the analytic continuation of multivalued functions and the need for covering spaces of non-simply connected planar domains—underscored the necessity for a general theory of space. Similarly, his work on moduli spaces of Riemann surfaces and potential theory demonstrated the importance of developing a broad and abstract magnitude theory capable of supporting spaces of any dimension, including infinite ones.

\medskip 

Regarding the question of determining the true geometry of space among the multitude of possibilities, Riemann offers a strikingly modern and empirical approach. He asserts:

\begin{quote}
\textit{``But hence flows as a necessary consequence that the propositions of geometry cannot be derived from general notions of magnitude, but that the properties which distinguish space from other conceivable triply extended magnitudes are only to be deduced from experience."}
\end{quote}

With this statement, Riemann emphasizes that the geometry of physical space cannot be determined purely through abstract reasoning or general principles of mathematics. Instead, it must be informed by empirical observations and experimental evidence, highlighting the interplay between mathematics and the physical sciences. This perspective not only anticipates the later developments of Einstein's theory of general relativity, where the geometry of spacetime is determined by physical interactions, but also reflects Riemann's profound understanding of the limitations of purely deductive reasoning in the study of space.

\medskip

In a later section, we will  discuss  one of the most overlooked yet revolutionary contributions of Riemann's lecture: how his exploration of the problem of space led him to ideas that laid the groundwork for {\it abstract set theory}, decades before Cantor formalized the subject. For now, however, let us turn our attention to Part II of Riemann's lecture, where he develops the technical framework for understanding the measure relations on manifolds, laying the foundation for Riemannian geometry.

\section{Curvature is the thing!}

The technical core of Riemann's \textit{Habilitationsvortrag} is concentrated in Part II, which has the long title:  
\textit{“Measure relations of which a manifoldness of \( n \) dimensions is capable on the assumption that lines have a length independent of position, and consequently that every line may be measured by every other.”}  
The technical content of the lecture   is condensed in a single, densely packed page. This one page is arguably one of  the deepest and most consequential pieces of writing in the history of science. 

\medskip

Having defined the concept of a manifold, and in particular \( n \)-dimensional manifolds, in Part I, Riemann proceeds in Part II to address two fundamental questions:
\begin{enumerate}
    \item How can one measure lengths of curves and, by extension, do geometry on an abstract manifold?
    \item How can all possible geometries be classified, at least locally?
\end{enumerate}

In modern terms, the second question can be framed as follows: How can one locally classify Riemannian metrics up to isometry, and what are the local isometry invariants of Riemannian manifolds? These two questions are distinct but interconnected, and both were answered with remarkable depth by Riemann, as we will explore in detail in this section.

\medskip

It was while addressing the second question, i.e., the local classification of Riemannian metrics up to isometry, that Riemann introduced his groundbreaking concept of \textit{sectional curvature}. This concept was purely mathematical in origin; curvature, in its general form, would later emerge as a fundamental tool in Einstein’s general theory of relativity and in the gauge theories of elementary particle physics. Riemann discovered that curvature is the true and faithful classifier of different geometries. In broad terms, he sketched a proof of the profound statement:  
\textit{Curvature determines the metric.}  
Of course, this assertion required a more rigorous formulation and proof, which was only fully accomplished many years later by \'{E}lie Cartan. We will return to this foundational question later in this section.

\medskip 

Riemann acknowledged his intellectual debt to Gauss, whom  he credited as his only guide for these investigations. In Riemann’s own words:  
\textit{“The foundations of these two parts of the question are established in the celebrated memoir of Gauss, ‘Disquisitiones generales circa superficies curvas.’”}

\medskip

Turning to the first question, namely how to measure lengths of curves on a manifold independently of the choice of coordinates, Riemann once again demonstrates extraordinary imagination. He envisions many possible ways to define such measurements but ultimately makes a remarkable and far-reaching choice that would shape the future of geometry and physics. Later developments, particularly in Einstein’s theory of general relativity, proved how fruitful Riemann’s choice was.

\medskip 

Riemann argues that one can define the length of a curve by breaking it into infinitesimally small segments and measuring the length of each segment. To do this, he posits that at each point \( x \) on the manifold, one must define a way to measure the length of an infinitesimal arc \( ds \) at that point. In modern terms, this requires defining a suitable metric—a norm, since it must be homogeneous and satisfy the triangle inequality—on each tangent space. Among the many possibilities, Riemann singles out square roots of quadratic forms  in the differentials \( dx^i \), the simplest and most natural choice. This leads to the expression for \( ds^2 \) as a \textit{positive definite quadratic differential:}
\[
    ds^2 = \sum_{i,j=1}^n g_{ij}(x) \, dx^i dx^j,
\]
where \( g_{ij}(x) \) is a symmetric, positive definite matrix that defines the Riemannian metric. The Euclidean metric, \( ds^2 = \sum_{i=1}^n (dx^i)^2 \), and the Gaussian first fundamental form for surfaces,  
\[
    ds^2 = E \, du^2 + 2F \, du \, dv + G \, dv^2,
\]
are special cases of this general framework. However, while the surfaces studied by Gauss derive their metric from their embedding in \( \mathbb{R}^3 \), Riemannian manifolds are entirely intrinsic; they exist independently of any ambient space. Riemannian geometry, as Riemann envisioned, is intrinsic from the outset, extending the ideas Gauss had only hinted at in his surface theory.

\medskip 

Once a quadratic line element—what we now call a \textit{Riemannian metric}—is defined on a manifold, the length of a curve $x(t)$, $a\le t\le b$, is computed as
\[
    L = \int ds = \int_a^b \sqrt{\sum g_{ij}(x(t)) \, \dot x^i(t)\dot x^j(t)}\, dt.
\]

Riemann justified his preference for a quadratic differential over higher-order ones by stating:
\begin{quote}
\textit{“The next case in simplicity includes those manifoldnesses in which the line-element may be expressed as the fourth root of a quartic differential expression. The investigation of this more general kind would require no really different principles, but would take considerable time and throw little new light on the theory of space, especially as the results cannot be geometrically expressed; I restrict myself, therefore, to those manifoldnesses in which the line-element is expressed as the square root of a quadric differential expression.”}
\end{quote}

The idea of more general metrics was later revisited by Paul Finsler in his 1918 dissertation at G\"{o}ttingen, giving rise to \textit{Finsler geometry}. While this more general framework is outside the scope of this discussion, it is interesting  to note that Riemann had already hinted at its possibility more than 60 years earlier.

\medskip

There is nothing intrinsic about the coefficients $g_{ij}$ of a  Riemannian metric. In fact moving to a new coordinate system $ \tilde{x}$,  one gets a different set of metric coefficients:
$$ds^2 =  \sum \tilde{g}_{kl}  d\tilde{x}^k d\tilde{x}^l,$$ 
with 
$$g_{ij}  = \sum \tilde{g}_{kl} \frac{\partial \tilde{x}^{k}}{\partial x^i}\frac{\partial \tilde{x}^{l}}{\partial x^j}.$$
And with this understood,   we arrive at  the central question of Riemann's  theory in his Habilitationsvortrag: when are two Riemannian metrics  locally isometric? That is, when can one transform a Riemannian metric into another by a change of coordinates? It was in answering this question that Riemann discovered his  {\it sectional curvature} and the {\it curvature tensor}, an expression for which  was given only  in   geodesic  normal coordinates  in his Vortrag, but later in his Commentatio paper in  arbitrary coordinate systems.  He starts by giving a  heuristic counting argument  to calculate the true degrees of freedom  in metric components and  finds  the number of functions needed to classify a metric:

\begin{quotation}

\noindent {\it ``Such an expression we can transform into
another similar one if we substitute for the $n$ independent variables functions of $n$ new
independent variables. In this way, however, we cannot transform any expression into any
other; since the expression contains $\frac{1}{2} n (n+1)$ coefficients which are arbitrary functions of 
the independent variables; now by the introduction of new variables we can only satisfy $n$
conditions, and therefore make no more than $n$ of the coefficients equal to given quantities.
The remaining $\frac{1}{2} n (n-1)$ are then entirely determined by the nature of the continuum 
to be represented, and consequently $\frac{1}{2} n (n-1)$ functions of positions are required for 
the determination of its measure relations.''}
\end{quotation} 

So the question is how to find these mysterious $\frac{1}{2} n (n-1)$ local functions on a Riemannian manifold.  Manifolds whose  metrics  can be brought to a  Euclidean form  are  very   special and Riemann  calls them   {\it flat}.  After this special class, he then sets out to  classify all local quadratic differentials with  the help of an almost unique  coordinate system, which is  now called  the {\it geodesic  normal  coordinate system.}  It is  obtained by projecting the straight lines in the tangent space passing through the origin to the corresponding geodesic curves on the manifold. This is unique up to a choice of an orthonormal frame  on the tangent space. As we shall next see, the mysterious  functions are obtained as the quadratic part of the Taylor expansion of the metric  in a  normal coordinate system. 

\medskip 

After the introduction of the  geodesic normal coordinates, whose existence  seems to be   obvious to Riemann,   the fireworks start! In just one page (see the box at the end of this section),   Riemann gives an expression for what came to be known as   the Riemann curvature tensor in a geodesic normal coordinate  system,   and he also defines the sectional curvature. He claims, correctly, that the sectional curvature determines the curvature tensor (as given in a geodesic normal coordinate system) and vice versa, and gives a very short and cryptic argument in support of his claim.   Then he  claims that for surfaces his measure of curvature reduces to Gaussian curvature up to a factor of $-\frac{3}{4}$. This is correct too and shows that Riemann must have done explicit calculations which do not appear in the text. On top of all this he makes the amazing claim that his curvature completely determines the metric. That is, he  solves  the local equivalence problem for Riemannian metrics that he had set out to solve.  All of his statements are correct, once curvature is understood as the curvature tensor together with its covariant derivatives (Cartan's theorem, below).  Moreover  his sketches   of proofs, as cryptic and difficult to follow  as they are, contain all the elements of  future rigorous proofs. There is just one point that is missing. In his Habilitationsvortrag  Riemann did not give a formula  for  the curvature tensor in an arbitrary coordinate system. This had to wait  for his Commentatio   paper  seven years later, where a general  expression for the curvature tensor was given and  it was shown that its non-vanishing  is an obstruction to flatness of the
 manifold, that is, being locally Euclidean; the converse, stated by Riemann, was proved later. 

\medskip 
 To give a sample of Riemann's style in his Vortrag, here is how  he  introduced his geodesic normal coordinate system:
 {\it ``For this purpose let us imagine that from any given point the system of shortest lines going out from it is constructed; the position of an arbitrary point may then be determined by the initial direction of the geodesic in which it lies, and by its distance measured along that line from the origin.''} One also needs to choose an orthonormal frame in the tangent space to fully fix the coordinates, but this non-uniqueness does not cause any problems.  Taylor expansion of the metric components  in this coordinate system leads to
 
 $$ g_{ij} (x)= g_{ij}(0) + \frac{\partial g_{ij}}{\partial x^k} (0) x^k +\frac{1}{2}\frac{\partial^2 g_{ij}}{\partial x^k \partial x^l} (0) x^kx^l + O(|x|^3),$$
 where summation over repeated indices is understood. Riemann asserts  that $g_{ij} (0) = \delta_{ij}$ and  $\frac{\partial g_{ij}}{\partial x^k} (0) =0$. Thus the metric information is encoded in the quadratic and higher-order terms. 
 Let 
 $$ c_{ijkl}=\frac{1}{2}\frac{\partial^2 g_{ij}}{\partial x^k \partial x^l} (0).$$
It can be shown that $c_{ijkl} = -\frac{1}{6}\left(R_{ikjl}+R_{iljk}\right)$ and conversely $R_{ijkl} = 2\left(c_{iljk}-c_{ikjl}\right)$,   where  $R_{ijkl}$  are components of the Riemann curvature tensor in the chosen geodesic normal coordinate system (with the sign convention for which $R_{ijij}>0$ on a sphere). For Riemann,   the  importance of $c_{ijkl}$  came from the fact that he could use them to define the 
$\frac{1}{2} n (n-1)$ {\it functions} he had suggested when counting degrees of freedom. 
He asserts, without giving a proof,  that 

 \begin{equation}
\label{Rtensor1}
   \sum_{ijkl} c_{ijkl}x^k x^ldx^idx^j = \frac{1}{3} \sum_{ijkl}c_{ijkl} (x^idx^k -x^kdx^i)(x^jdx^l - x^ldx^j).
   \end{equation}
% or equivalently, for all $v, w$ in the tangent space at $x$,
% \begin{equation}
% \label{Rtensor2}
% \frac{1}{2} \sum_{ijkl}\frac{\partial^2 g_{ij}}{\partial x^k \partial x^l} (0) dx^k(v) dx^l(w) =\frac{1}{3} \sum_{ijkl} c_{ijkl}  (dx^k \wedge  dx^l) % \cdot  (dx^k \wedge  dx^l) (v, w).
% \end{equation}
  Accepting this, it is not difficult to see that
for any two-dimensional subspace
$W$ of the tangent space,  the quantity  assigned to $W$,  
$$ {\rm Sec} (W):  = -3\,\frac{ Q(v, w)}{ \| v\wedge w\|^2}, \quad \quad \text{$v, w$ any basis of $W$} $$
is well defined and independent of the choice of basis. Here $Q(v, w)$ is the bidifferential defined by \eqref{Rtensor1}. This function ${\rm Sec} (W)$ is  what is now called the {\it sectional curvature} of the Riemannian manifold. We should also add that Riemann gave an alternative, and much more conceptual, definition of sectional  curvature  in  his lecture using Gaussian curvature of surfaces. Given a point on the manifold and a two-dimensional subspace in the tangent space at that point, Riemann defines a surface consisting of all geodesic lines passing through the point and tangent to the given  two-dimensional 
subspace. He  takes the Gaussian curvature of this surface at the given point as the value of his sectional  curvature for the two-dimensional subspace.

\medskip 

 Now the  desired functions of Riemann are obtained by choosing a local orthonormal frame $e_1, \dots, e_n$ and the planes spanned by $e_i, e_j, i < j$. The number of these planes, $\frac12 n(n-1)$, is the number of functions Riemann counts; the sectional curvatures of all planes, not only these, determine the curvature tensor.
% As to why \eqref{Rtensor1} should be true, it is a purely algebraic fact that its validity is equivalent to the relations 
% \begin{align*}
% c_{ijkl} = c_{jikl} &= c_{jilk}&\\
% c_{ijkl}=c_{klij} & &\\
% c_{lijk}+c_{ljki}+ c_{lkij}&= 0&
% \end{align*}
% The  first  set is obvious because of symmetry of mixed partial derivatives and the symmetry $g_{ij}= g_{ji}$. 
Of his measure of curvature for surfaces, Riemann writes: {\it ``Multiplied by $-\frac{3}{4}$  it becomes equal to the quantity which
Privy Councillor Gauss has called the total curvature of a surface.''}

\medskip

The most remarkable claim  of Riemann in his Habilitation Lecture is that  the sectional curvature determines the metric:
\begin{quote}
{\it  ``For the determination
of the measure-relations of a manifoldness capable of
representation in the assumed form we found that
$\frac{1}{2} n (n - 1)$ place-functions were necessary; if,
therefore, the curvature at each point in $\frac{1}{2} n (n - 1)$
surface-directions is given, the measure-relations of the
continuum may be determined from them---provided there be no
identical relations among these values, which in fact, to speak
generally, is not the case.  In this way the measure-relations of
a manifoldness in which the line-element is the square root of a
quadric differential may be expressed in a manner wholly
independent of the choice of independent variables.''}
\end{quote}
As we said before,  this statement has to be made precise and then  it is correct. This was done many years later by the  French geometer \'Elie Cartan. This result is the  crowning technical achievement of  Riemann in his Habilitationsvortrag and  is an answer to his original question: how to classify   Riemannian metrics, at least locally.

\medskip

Here is  Clifford's English translation of the  most difficult part of Riemann's text, namely Section II.2, which in the above we  explained  in some detail.

\bigbreak

\fbox{ \begin{minipage}{38em}

\vskip 0.5cm

\nobreak\medskip

\S~II.2.
 {\it For this purpose let us imagine that from any given point the
system of shortest lines going out from it is constructed; the
position of an arbitrary point may then be determined by the
initial direction of the geodesic in which it lies, and by its
distance measured along that line from the origin.  It can
therefore be expressed in terms of the ratios $dx_0$ of the
quantities $dx$ in this geodesic, and of the length~$s$ of this
line.  Let us introduce now instead of the $dx_0$ linear
functions $dx$ of them, such that the initial value of the square
of the line-element shall equal the sum of the squares of these
expressions, so that the independent variables are now the
length~$s$ and the ratios of the quantities $dx$.  Lastly, take
instead of the $dx$ quantities
$x_1, x_2, x_3,\ldots, x_n$ proportional to them, but such that
the sum of their squares $= s^2$.  When we introduce these
quantities, the square of the line-element is $\sum dx^2$ for
infinitesimal values of the $x$, but the term of next order in it
is equal to a homogeneous function of the second order of the
$\frac{1}{2} n (n - 1)$ quantities
$(x_1 \, dx_2 - x_2 \, dx_1)$,
$(x_1 \, dx_3 - x_3 \, dx_1) \, \ldots$
an infinitesimal, therefore, of the fourth order; so that we
obtain a finite quantity on dividing this by the square of the
infinitesimal triangle, whose vertices are
$(0,0,0,\ldots)$, $(x_1, x_2, x_3,\ldots)$,
$(dx_1, dx_2, dx_3,\ldots)$.
This quantity retains the same value so long as the $x$ and the
$dx$ are included in the same binary linear form, or so long as
the two geodesics from $0$ to $x$ and from $0$ to $dx$ remain in
the same surface-element; it depends therefore only on place and
direction.  It is obviously zero when the manifold represented is
flat, \emph{i.e.}, when the squared line-element is reducible to
$\sum dx^2$, and may therefore be regarded as the measure of the
deviation of the manifoldness from flatness at the given point in
the given surface-direction.  Multiplied by $-\frac{3}{4}$ it
becomes equal to the quantity which Privy Councillor Gauss has
called the total curvature of a surface.  For the determination
of the measure-relations of a manifoldness capable of
representation in the assumed form we found that
$\frac{1}{2} n (n - 1)$ place-functions were necessary; if,
therefore, the curvature at each point in $\frac{1}{2} n (n - 1)$
surface-directions is given, the measure-relations of the
continuum may be determined from them---provided there be no
identical relations among these values, which in fact, to speak
generally, is not the case.  In this way the measure-relations of
a manifoldness in which the line-element is the square root of a
quadric differential may be expressed in a manner wholly
independent of the choice of independent variables.  A method
entirely similar may for this purpose be applied also to the
manifoldness in which the line-element has a less simple
expression, \emph{e.g.}, the fourth root of a quartic
differential.  In this case the line-element, generally speaking,
is no longer reducible to the form of the square root of a sum of
squares, and therefore the deviation from flatness in the squared
line-element is an infinitesimal of the second order, while in
those manifoldnesses it was of the fourth order.  This property
of the last-named continua may thus be called flatness of the
smallest parts.  The most important property of these continua
for our present purpose, for whose sake alone they are here
investigated, is that the relations of the twofold ones may be
geometrically represented by surfaces, and of the morefold ones
may be reduced to those of the surfaces included in them; which
now requires a short further discussion.} \end{minipage}  }
\vskip 1cm

\section{Applications to space}
 \begin{quotation} \noindent {\it ``Precisely the impossibility of deciding a priori between $\Sigma$   and $ S $ gives the clearest proof that
Kant was not justified in asserting that space is just the form of our perception.''}\\
― Gauss\footnote{Gauss, Letter to Bolyai (senior), 1832. In Bolyai's Appendix, $\Sigma$ denotes the geometry in which Euclid's parallel postulate holds, and $S$ the one in which it fails.}

\end{quotation}

In Part III of his Habilitation Lecture, Riemann applies the ideas and results developed in Parts I and II to the {\it problem of space}—a question that had occupied mathematicians and natural philosophers for over two millennia: What is the true geometry of the space we inhabit? Is it Euclidean, as Euclid so elegantly formulated and attempted to axiomatize? Or could it be one of the newly emerging non-Euclidean geometries, independently discovered—though still lacking concrete models—by Gauss, Bolyai, and Lobachevsky? Or perhaps it is something else entirely, a geometry yet to be conceived?  
It is this last possibility that Riemann’s investigations illuminate in a way unknown to his predecessors. In stark contrast to earlier approaches, he considers the radical notion that space may be a three-dimensional manifold equipped with a Riemannian metric—or possibly even a non-Riemannian one. In the latter case, the lengths of curves remain positive but are measured using differential expressions of order higher than two. Moreover, Riemann does not take for granted that space must be a smooth manifold; he even entertains the idea that it could be discrete—a zero-dimensional manifold—an idea we shall revisit later.  
Riemann’s work thus reveals a remarkable imagination and an intellectual openness that were, and remain, exceptionally rare.

\medskip

Another novelty in Riemann's approach to finding the true geometry of space is that, unlike his predecessors, perhaps with the exception of Gauss and Lobachevsky, he firmly believed that  the geometry of space will ultimately be decided by experiment, and above all by  understanding the nature of forces that bind it at short distances. This is of course in sharp contrast  to the  ideas of philosophers like Immanuel Kant, who believed that Euclidean geometry is an example of his synthetic a priori knowledge, that is,    knowledge independent of experience that nevertheless extends our concepts rather than analyzing them.
\medskip 

At  a technical level,  the {\it curvature} of the space, and to a lesser extent its {\it topology},  are  Riemann's  main tools, developed by none other than  himself,  to differentiate between different geometries. Now of course we should know that by curvature he really means sectional curvature.

\medskip

If we assume  the metric of the space  is given by a quadratic differential, that  is, by a  Riemannian metric, several natural cases can be  considered first. These  are  spaces of constant curvature. This  covers Euclidean and non-Euclidean geometries:\\

\begin{quotation}
\noindent {\it ``First, they may be expressed thus: that the curvature at each point is zero in three
surface directions; and thence the metric properties of space are determined if the sum
of the angles of a triangle is always equal to two right angles.\\
Secondly, if we assume with Euclid not merely an existence of lines independent of
position, but of bodies also, it follows that the curvature is everywhere constant; and then
the sum of the angles is determined in all triangles when it is known in one.''}
\end{quotation}

\medskip

Notice that to verify his last claim, one needs to use the local Gauss-Bonnet theorem of Gauss since, for surfaces  of constant curvature, it shows that  knowing the sum of angles and the area of one geodesic triangle gives the value of the (constant) curvature. 

\medskip

Modern readers of Riemann need to translate some of his invented terminology to   modern mathematical  language.  When Riemann speaks of     {\it ``relations of     extension or partition''}  or of {\it ``extensive properties''}, he means {\it topology} and {\it topological properties} of the space. The {\it metric properties} of the space he refers to as {\it ``measure relations''}.  

\medskip

As to the question of  possible topologies and geometries of space and the role of experiment in detecting them,  in particular the difference between  probing the space at infinitely large distances  and at infinitely small ones, he makes   the following  remarkable statement:\\

\begin{quotation}
\noindent {\it  ``\dots it remains to discuss  the question how, in what degree, and to what extent these
assumptions are borne out by experience. In this respect there is a real distinction between
mere extensive relations, and measure relations; in so far as in the former, where the
possible cases form a discrete manifoldness, the declarations of experience are indeed
not quite certain, but still not inaccurate; while in the latter, where the possible cases
form a continuous manifoldness, every determination from experience remains always
inaccurate: be the probability ever so great that it is nearly exact. This consideration
becomes important in the extensions of these empirical determinations beyond the limits of
observation to the infinitely great and infinitely small; since the latter may clearly become
more inaccurate beyond the limits of observation, but not the former.''}
\end{quotation}

Assuming the space is a  three-dimensional manifold, and pondering   its topology and geometry, a first question is whether  it is  open or closed, or of finite or infinite volume,  about which he says:  \\

\begin{quotation}
\noindent {\it ``In the extension of space construction to the infinitely great, we must distinguish
between unboundedness and infinite extent, the former belongs to the extent relations,
the latter to the measure relations. That space is an unbounded three-fold manifoldness, is
an assumption which is developed by every conception of the outer world; according to
which every instant the region of real perception is completed and the possible positions
of a sought object are constructed, and which by these applications is for ever confirming
itself. The unboundedness of space possesses in this way a greater empirical certainty than
any external experience. But its infinite extent by no means follows from this; on the other
hand if we assume independence of bodies from position, and therefore ascribe to space
constant curvature, it must necessarily be finite provided this curvature has ever so small
a positive value. If we prolong all the geodesics starting in a given surface element, we
should obtain an unbounded surface of constant curvature, i.e., a surface which in a flat
manifoldness of three dimensions would take the form of a sphere, and consequently be
finite.''}\\
\end{quotation}

\begin{quotation}
\noindent {\it  ``The questions about the infinitely great are for the interpretation of nature useless
questions. But this is not the case with the questions about the infinitely small. It is
upon the exactness with which we follow phenomena into the infinitely small that our
knowledge of their causal relations essentially depends. The progress of recent centuries in
the knowledge of mechanics depends almost entirely on the exactness of the construction
which has become possible through the invention of the infinitesimal calculus, and
through the simple principles discovered by Archimedes, Galileo, and Newton, and
used by modern physic. But in the natural sciences which are still in want of simple
principles for such constructions, we seek to discover the causal relations by following the
phenomena into great minuteness, so far as the microscope permits. Questions about the
measure relations of space in the infinitely small are not therefore superfluous questions.''}\\
\end{quotation}

As we saw earlier, an interesting possibility considered by Riemann is that the metric is not a Riemannian metric, but a more general kind of metric,  like a Finsler metric.   This was mentioned   by Riemann in Part II of his lecture without going into details.  That being a possibility,  in this case,  Riemann contends that:\\

\begin{quotation}
\noindent {\it ``Still more complicated relations may exist if we no
longer suppose the linear element expressible as the square root of a quadric differential.
Now it seems that the empirical notions on which the metrical determinations of space are
founded, the notion of a solid body and of a ray of light, cease to be valid for the infinitely
small. We are therefore quite at liberty to suppose that the metric relations of space in the
infinitely small do not conform to the hypotheses of geometry; and we ought in fact to
suppose it, if we can thereby obtain a simpler explanation of phenomena.''}\\
\end{quotation}

Thinking about the nature of geometry in the infinitely small and how much one can learn by probing the space in that direction,  he ends his lecture with  the following thoughts:\\

\begin{quotation}
\noindent{\it ``The question of the validity of the hypotheses of geometry in the infinitely small is
bound up with the question of the ground of the metric relations of space. In this last
question, which we may still regard as belonging to the doctrine of space, is found the
application of the remark made above; that in a discrete manifoldness, the ground of its
metric relations is given in the notion of it, while in a continuous manifoldness, this ground
must come from outside. Either therefore the reality which underlies space must form
a discrete manifoldness, or we must seek the ground of its metric relations outside it, in
binding forces which act upon it.

The answer to these questions can only be got by starting from the conception of
phenomena which has hitherto been justified by experience, and which Newton assumed
as a foundation, and by making in this conception the successive changes required by facts
which it cannot explain. Researches starting from general notions, like the investigation
we have just made, can only be useful in preventing this work from being hampered by
too narrow views, and progress in knowledge of the interdependence of things from being
checked by traditional prejudices.

This leads us into the domain of another science, of physic, into which the object of
this work does not allow us to go to-day.''}
\end{quotation}

\section{Riemann and set theory}

The concept  of  {\it set} is a cornerstone of modern mathematics. It is the most primordial form of the notion of space. A set is  a space devoid of any extra structure, free and pure. The introduction of set theory in mathematics had profound implications for its development.  It is hard to imagine modern  mathematics without the use of set theory. Is there any link to Riemann here? The answer is yes, as we intend to show in this section. 

\medskip

Readers of and commentators on Riemann's Habilitation Lecture   usually identify Riemann's notion of {\it Mannigfaltigkeit} with the modern notion of a {\it manifold}.  It is, however, important to realize that what Riemann calls a {\it Mannigfaltigkeit} and what he means by it is a much more general  concept that includes  modern {\it manifolds} as a special case. In fact for Riemann  a Mannigfaltigkeit is a set, using    modern  terminology, plus possibly some extra structure imposed on that set.
What extra structures to add purely depends on the context one is working in. In this regard   what Riemann calls a {\it diskrete Mannigfaltigkeit} is exactly an abstract set in the sense of Cantor in  modern mathematics,  no more, no less.  
It is  quite instructive to compare Cantor's definition of a set  with Riemann's definition of a diskrete Mannigfaltigkeit. In Part I of  his  lecture, Riemann says:

\begin{quotation}
\noindent {\it ``Magnitude notions are only possible where there is an antecedent general
notion which admits of different specialisations. According as there exists among these
specialisations a continuous path from one to another or not, they form a continuous or
discrete manifoldness: the individual specialisations are called in the first case points,
in the second case elements, of the manifoldness. Notions whose specialisations form
a discrete manifoldness are so common that at least in the cultivated languages any things
being given it is always possible to find a notion in which they are included. (Hence
mathematicians might unhesitatingly found the theory of discrete magnitudes upon the
postulate that certain given things are to be regarded as equivalent.) On the other hand,
so few and far between are the occasions for forming notions whose specialisations make
up a continuous manifoldness, that the only simple notions whose specialisations form
a multiply extended manifoldness are the positions of perceived objects and colours. More
frequent occasions for the creation and development of these notions occur first in the
higher mathematic.''}
\end{quotation}

 \noindent This should be compared with Cantor's definition of an abstract  set:
\begin{quotation}
\noindent {\it ``By  an  aggregate we  are  to  understand any collection into a whole  $M$ of definite and separate objects  $m$  of our intuition or our thought. These objects are called the  elements of $M$.''}\endnote{Georg Cantor: Beitr\"age zur Begr\"undung der transfiniten Mengenlehre,  Mathematische Annalen 46 (1895), p. 481. Original German:   {\it ``Unter einer Menge verstehen wir jede Zusammenfassung $M$ von bestimmten wohlunterschiedenen Objekten $m$ unserer Anschauung oder unseres Denkens (welche die Elemente von $M$ genannt werden) zu einem Ganzen.''}}
\end{quotation}
Here is the first paragraph of an article by Cantor from 1891 where  he introduced his famous {\it ``diagonal 
argument"}  to show that the set of real numbers is not countable. See the endnotes for an English translation\endnote{
On an Elementary Question in the Theory of Sets

By Georg Cantor (Halle a. S.).

In the article titled \textit{On a Property of the Collection of All Real Algebraic Numbers} (\textit{Journal für Mathematik}, Vol. 77, p. 258), a proof can probably be found for the first time for the theorem that there exist infinite sets  which cannot be put into a one-to-one correspondence with the totality of all finite whole numbers \(1, 2, 3, \ldots, \nu, \ldots\), or, as I prefer to express it, which do not have the cardinality of the sequence of numbers \(1, 2, 3, \ldots, \nu, \ldots\). From what is proved in § 2, it immediately follows, for example, that the totality of all real numbers in any given interval \((a \ldots b)\) cannot be represented in the sequential form:
\[
\omega_1, \omega_2, \omega_3, \ldots.
\]
However, a much simpler proof of this theorem can be given, which is independent of the consideration of irrational numbers.}.

  \begin{figure}[H]
\begin{center}
\includegraphics[scale=0.3]{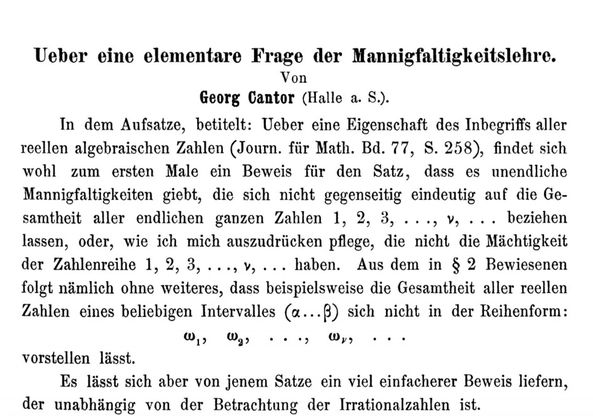}
\end{center}
\caption{Cantor's article from 1891 where he introduced his  diagonal argument to show that real numbers are not countable.}
\end{figure}

Thus Cantor's Menge is exactly what Riemann calls a diskrete Mannigfaltigkeit. In fact in  his first writings on set theory  Cantor used  Riemann's term, Mannigfaltigkeit,   to refer to his sets.\footnote{See, e.g., G. Cantor, {\it Ein Beitrag zur Mannigfaltigkeitslehre,} Journal für die reine und angewandte Mathematik 84 (1878), or   {\it Grundlagen einer allgemeinen Mannigfaltigkeitslehre}, 1883.}  It was only later that the terms Menge (set) and Mengenlehre (set theory) were used by Cantor in reference  to his set theory. Riemann already distinguished a countable series of determinations from a continuous manifold of them.  He was also  aware of the difference between the cardinality of the continuum and that of a  countable set, a fact which was first proved by Cantor.  Here is the last paragraph from Part I of Riemann's lecture: 

\begin{quote} {\it “There are manifoldnesses in which the determination of position requires not a finite number, but either an endless series or a continuous manifoldness of determinations of quantity. Such manifoldnesses are, for example, the possible determinations of a function for a given region, the possible shapes of a solid figure, \&c.”}
\end{quote}

\medskip 

As a digression, and to add a bit of mathematics to our discussion, let us give three different proofs of this fact, namely that $\mathbb{R}$ is not a countable set. Our first proof uses  measure theory.  Let us see what happens if we have a bijection $f: \N \to \R$.   We will magnify each $f(n)$ by taking around $f(n)$ an interval of size $\frac{1}{2}$ for $n=1$, $\frac{1}{4}$ for $n=2$, $\frac{1}{8}$ for $n=3$ and so on. We see that the  length of the union of these intervals is at most the sum
$$\frac{1}{2} + \frac{1}{4} + \cdots =1$$  
and that therefore they cannot  cover  $\mathbb{R}$. This  of course contradicts the fact that $f$ is a surjection.  

\medskip 
Cantor's argument is that  if we take any set $X$, there is no map $f$ from this set into the set $P(X)$ of subsets of $X$ that is surjective, i.e., such that for any subset  $Y \subset X$ there is an $x$ in $X$ with $f(x)=Y$. On reflection one understands that the set $Z$ of $x$'s such that $x$ does not belong to $f(x)$ leads to an absurdity if there exists $z$ such that $Z=f(z)$.

\medskip 

Our third proof is topological and again is very general. The French mathematician Ren\'e Baire showed that a space like $\mathbb{R}$  cannot be filled by a sequence of `thin'  closed subsets. Here we encounter some  topology vocabulary. A subset $F$ of $\mathbb{R}$  is  called closed when it cannot be exited, more precisely when any point not in $F$ is at a non-zero distance from $F$. A closed subset $F$ of $\mathbb{R}$ is  called thin  if it contains no intervals.  With the above notation, if there were a surjection  $f$  from $\N$ to  $\mathbb{R}$, this would contradict Baire's theorem since for each $n$, $\{f(n)\}$ is a thin closed subset of $\mathbb{R}$.

\medskip

Cantor's intellectual debt to Riemann goes even deeper than (possibly) borrowing the terminology of {\it Mannigfaltigkeiten} from him.  Let us explain this point. Cantor developed his {\it transfinite set theory}  in the form of {\it ordinal numbers}  and  {\it cardinal numbers}  in the years 1874-1897 largely  as a result of his study  of  the problem of {\it sets of uniqueness} in the theory of  trigonometric series, a problem arising from Riemann's work in his {\it Habilitationsschrift}  of 1853, which Heine put to Cantor.\footnote{{\it \"Uber die Darstellbarkeit einer Function durch eine trigonometrische Reihe}, Abhandlungen der Königlichen Gesellschaft der Wissenschaften zu G\"{o}ttingen, 13.}  The question is:  if  a function can be expressed as a trigonometric series, to what extent is this representation   unique?  This question  clearly boils down to the following problem. Assume for a given trigonometric series 
$$\sum_{n=0}^{\infty} (a_n \cos nx + b_n \sin nx) =0, \quad \quad   \, \, x \in S.$$
  Riemann  asked for what sets of real numbers $S$ one can conclude that $a_n =0$ for all $n\geq 0$ and $b_n =0$ for all $n\geq 1$. Riemann did not obtain a conclusive result, but introduced some important ideas and results like the Riemann-Lebesgue lemma, that were later used by Cantor and others
to tackle the question of uniqueness. 
After his doctoral work  and his first few papers, which were all  on number theory, Cantor  was  attracted to this problem of sets of uniqueness of Riemann. In  a paper  in 1870,\footnote{{\it Beweis, dass eine für jeden reellen Werth von x durch eine trigonometrische Reihe gegebene Function f(x) sich nur auf eine einzige Weise in dieser Form darstellen lässt}, Journal für die reine und angewandte Mathematik 72 (1870), 139-142.}  he  showed that for $S= \mathbb{R}$,  all coefficients must vanish.  This was an excellent result but Cantor knew that it is not the best possible result. In  subsequent 
papers   he  showed that the uniqueness result still holds  when $S$ is the complement of  a  finite  set of real numbers and even when $S$ is the complement of a closed set some finite derived set of which, in the sense defined below, is empty (1872); the case of the complement of every countable closed set is due to Lebesgue (1903).   An important concept introduced by Cantor was the {\it derived set}  $S'$ of a set of real numbers, defined as the set of its limit points. Using this concept, Cantor could identify more and more general sets of uniqueness (the exceptional sets $E=\mathbb{R}\setminus S$ for which uniqueness holds).  Facing  sets of real numbers of more and more general character gradually led Cantor to his  theory of ordinal and cardinal numbers and the formulation of  the {\it continuum hypothesis}. 

\medskip 

 Since the history of set theory and Cantor's work is very well documented, we won't get into that any further.  
So let us just say this. Years later the American mathematician Paul Cohen also studied  this question  of sets of uniqueness  for trigonometric series in his Chicago doctoral thesis of 1958: {\it Topics in the Theory of Uniqueness of Trigonometrical Series}. Later,   in 1963, in a work which seems far removed from his thesis work,  Cohen   proved that  
the {\it continuum hypothesis} cannot be derived from the Zermelo-Fraenkel (ZF) axioms of set theory. Together with an earlier  result of 
G\"{o}del  this showed that the continuum hypothesis is independent of the ZF axioms of set theory. We see that  Cantor and Cohen  studied the problem of sets of uniqueness, initiated by Riemann  in the theory of  trigonometric series,  and both went on to make   fundamental contributions to set theory as well!

  \begin{figure}[H]
\begin{center}
\includegraphics[scale=0.45]{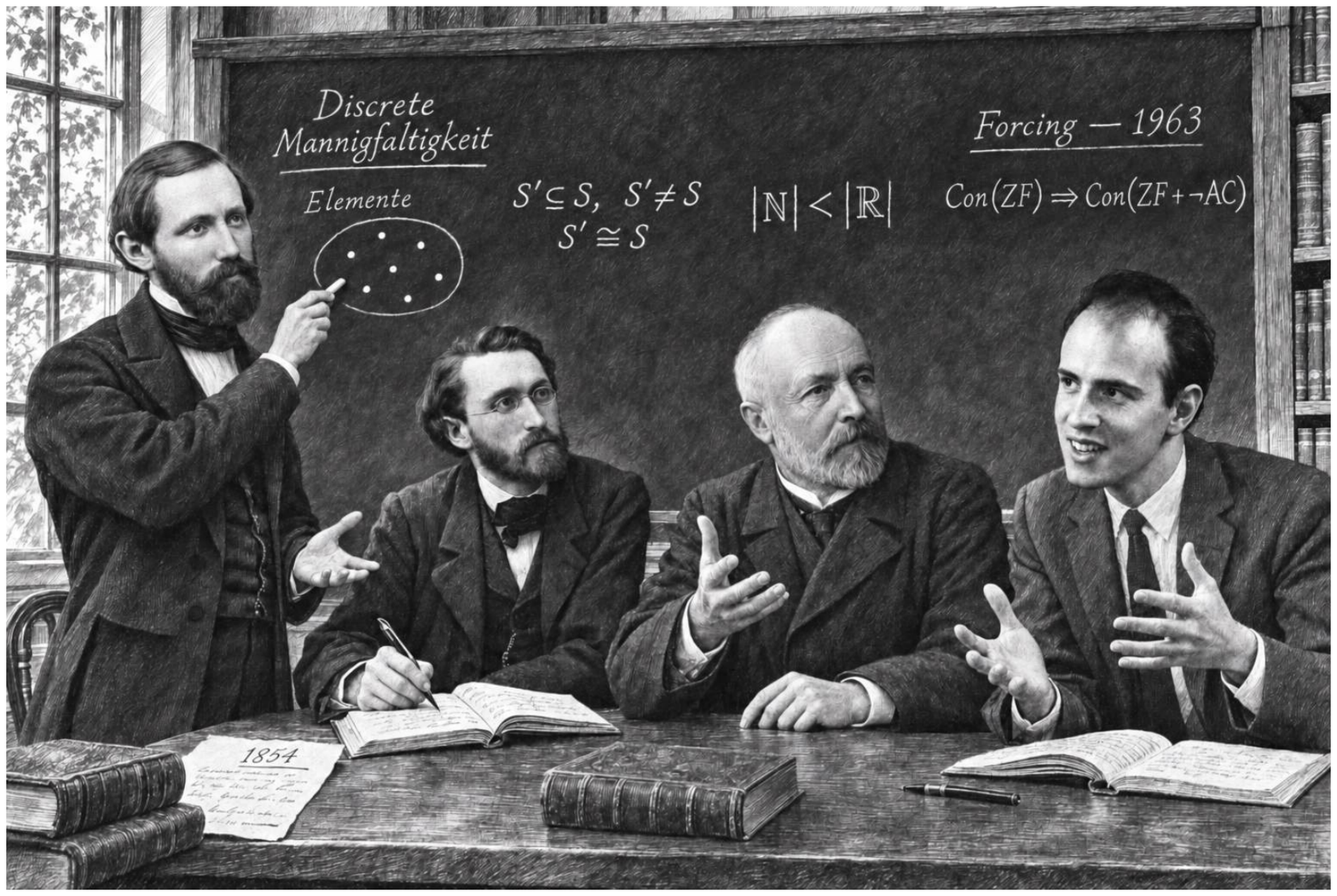}
\end{center}
\caption{An imagined conversation on sets and infinity between Riemann, Dedekind, Cantor, and Paul Cohen. Riemann introduces his diskrete Mannigfaltigkeit, while the discussion moves through infinite sets, different sizes of infinity, and Cohen’s independence result. In his Habilitation Lecture, Riemann  describes discrete manifoldness in terms of distinct “elements” and compares discrete collections by counting. This provides the conceptual starting point for the imagined meeting.}
\end{figure}

\section{A mathematician in search of a language} 

\begin{quote}
{\it ``The world was so recent that many things lacked names, and in order to indicate them it was necessary to point."} \\
― Gabriel Garc\'{\i}a M\'arquez\footnote {\it One Hundred Years of Solitude.}
\end{quote}

 Riemann's mathematics  was way ahead  of  its time and  there was  yet  no adequate mathematical  language    to fully capture  his ideas. For example, as we saw earlier, to correctly develop  his new   {\it intrinsic geometry},   as a very first step he needed the language of abstract sets:  sets of points that exist on their own without any reference to an ambient Euclidean space. 
This simply did not exist at the time of Riemann, so Riemann  worked out a definition of  what he called  discrete manifolds.   These are exactly abstract sets devoid of any extra structure.  He noticed that   such sets have  no distinguishing property except  their cardinality. Notions of  set   and cardinality of sets  later  appeared in  Cantor's set theory  and form the foundation stone of modern mathematics. 
After this preliminary step, Riemann needed  to define   notions akin  to {\it continuity} in a very general setting,  continuous curves,  and continuous maps between spaces.    The necessary concepts here,  the notions of {\it topology} and  {\it topological space},  took many years to develop, and a formal definition of the kind used today, based on {\it open sets},   was only arrived  at through   Hausdorff's work of 1914 and its refinements in the 1920s.

\medskip 

Let us  summarize some of the modern concepts that appear, intuitively,  for the first time  in Riemann's Habilitation Lecture and his Commentatio paper.
\begin{itemize}
\item Sets, cardinality of a set, discrete manifolds.
\item Topology, topological space, connectedness, compactness, topological  type. 
\item $n$-dimensional topological and smooth manifolds, coordinate charts, infinite-dimensional manifolds and spaces of functions as their examples.

\item Metric relations in a manifold, Riemannian metrics, more general metrics.

\item The geodesic normal coordinate system, the curvature of a Riemannian manifold, the sectional curvature, the relation between   the two.

\item Local classification of Riemannian metrics up to isometry via curvature.

\item Spaces of constant curvature  and their metric.

\end{itemize}

\section{Riemann's Commentatio paper}

\begin{quote}
{\it  ``I  had the decisive idea of the analogy between the mathematical problem of the theory and the Gaussian theory of surfaces only in 1912, however, after my return to Zurich, without being aware at that time of the work of Riemann, Ricci, and Levi-Civita. This was first brought to my attention by my friend Grossmann when I posed to him the problem of looking for generally covariant tensors whose components depend only on derivatives of the coefficients $g_{\mu \nu}$
 of the quadratic fundamental invariant   $ g_{\mu \nu} dx^{\mu} dx^{\nu}.$"} \\
― Albert Einstein\endnote{Albert Einstein, quoted in {\it `Subtle is 
the Lord\ldots'}  by Abraham Pais.}
\end{quote}

As we saw earlier,  Riemann's guiding technical question in his Habilitation Lecture  was the local equivalence problem for Riemannian metrics. That is, to classify  Riemannian metrics up to local isometry and in particular to find necessary and sufficient conditions for a metric
$$ds^2= \sum g_{ij}dx^i dx^j$$ to be locally isometric  to a flat Euclidean  metric
$$ds^2 = \sum (dx^i)^2.$$  Posed as such, this is a question of finding the {\it integrability conditions} for  a system of overdetermined partial differential equations.  But Riemann's solution in his Habilitation Lecture was  mostly geometric and he did  not pursue the question as a problem in   partial differential equations.  Instead,   he  defined the sectional curvature and argued that basically the sectional curvature determines the local isometry type of the metric. In particular he stated that the vanishing of the  sectional curvature is a necessary and sufficient condition for the metric to be  locally Euclidean. Furthermore, he  showed that the second derivatives of the metric components  in  a geodesic normal coordinate  system,
$$ c_{ijkl}=\frac{1}{2}\frac{\partial^2 g_{ij}}{\partial x^k \partial x^l} (0),$$
determine the sectional curvature and  are  determined by the sectional curvature.  

 \medskip 

What is missing in  Riemann's Habilitation Lecture is an expression for the curvature   in an {\it arbitrary coordinate system}. In fact there is no indication in the text that  he had thought about this question.
Now it can be shown  that the $c_{ijkl}$'s  are, up to a symmetrization and an overall factor of $-\frac{1}{3}$,  components of the Riemann curvature tensor in a  geodesic normal coordinate system,  and that is the closest that Riemann gets to  the curvature tensor in his Habilitation Lecture.  For Riemann  the  importance of the $c_{ijkl}$'s came from the fact that he could use them to define his
$\frac{1}{2} n (n-1)$ {\it functions} to classify the metric up to local isometry.

\medskip

This question of finding an expression for the curvature tensor  in an arbitrary coordinate system was only dealt with, although quite indirectly and more or less by a happy coincidence,    in Riemann's Commentatio paper. 
 In 1861 Riemann submitted this   paper to enter a prize  competition set by the Paris Academy on a  problem of heat conduction in solid bodies.  The  paper is   in Latin with a long title:

 \begin{quotation} 
    \noindent  {\it A mathematical treatise in which an attempt is made to answer the question proposed
by the most illustrious Academy of Paris: To find what must be the thermal
state of an indefinite homogeneous solid body so that a system of isothermal curves,
at a given instant, remain isothermal after an arbitrary time, in such a way that
the temperature at a point can be expressed in terms of time and of two other
independent variables.}\endnote{{\it  Commentatio
Mathematica, qua respondere tentatur quaestioni ab Ill\textsuperscript{ma} Academia Parisiensi
propositae: Trouver quel doit \^etre l’\'etat calorifique d’un corps solide homog\`ene ind\'efini pour qu’un syst\`eme de courbes isothermes, \`a un instant donn\'e, restent
isothermes apr\`es un temps quelconque, de telle sorte que la temp\'erature d'un point
puisse s'exprimer en fonction du temps et de deux autres variables ind\'ependantes.}} 
\end{quotation}

This paper is  usually  referred to as {\it Commentatio}, in reference to its Latin title.  In his submission letter to the Academy,  Riemann explains that his French was not good enough to write the paper in French.  So  Latin was  perhaps chosen as a compromise between French and German.   The submission date was  1st  July 1861, the last day to enter the competition. The prize was  a gold medal valued at 3,000 francs.  The prize was not given and the competition was eventually called off in 1868 without any winner.
Lack of time, as Riemann himself says at its end, did not allow him to fully develop his ideas in the paper, and, as he himself acknowledged, he treated only a special case.  Riemann's Commentatio  was first published posthumously in his 1876 collected works   edited by Heinrich Weber with the cooperation of Richard  Dedekind.  As  we shall see, the question posed by the Paris Academy, and especially Riemann's approach, played an important role in the development of Riemannian geometry and the elucidation of the curvature tensor in general coordinate systems.

\medskip

The relation between the Habilitation Lecture and Commentatio is not straightforward, and the two papers are quite different in their scopes and methods. Commentatio treats the Academy's question as a problem in integrability of a system of overdetermined partial differential equations. Most probably it was only through his calculations that Riemann saw a link between  this  work and  his earlier work on geometry, though Cogliati argues that geometrical considerations played a very important role in it.\endnote{A. Cogliati, {\it Riemann's Commentatio Mathematica, a reassessment}, Revue d'histoire des math\'ematiques 20 (2014), 73-94.} 
The main calculation, amounting to deriving the integrability conditions,  is clearly stated in part 2 of  Commentatio:

\begin{quotation}
\noindent {\it 
\begin{center}Second Part \\
Concerning the transformation of the expression  $\sum_{ij} b_{ij} ds_ids_j$ into the given form $\sum_{ij} a_{ij}dx_idx_j$.
\end{center}
In the case when the question of the most illustrious Academy is restricted to
homogeneous bodies in which the conductivity coefficients are constant, let us consider the conditions under which the expression  $\sum_{ij} b_{ij} ds_ids_j$   can be transformed into the form $\sum_{ij} a_{ij}dx_idx_j$
with constant coefficients    $a_{ij}$ by making the
quantities $s$ equal to functions of $x$. Having done that, let us then briefly consider
the transformation to any other form.
Now, the expression $\sum_{ij} a_{ij}dx_idx_j$  can always be transformed into $ \sum_i (dx_i)^2$  provided that it is a positive form in the $dx$'s. So, if  $\sum_{ij} b_{ij} ds_ids_j$  can be transformed to $\sum_{ij} a_{ij}dx_idx_j$ then it can also be transformed to the   $\sum_i (dx_i)^2$ and vice versa. Therefore let us discover when it can be transformed to  $ \sum_i (dx_i)^2$.  }
\end{quotation}

\begin{quotation}
{\it 
[derivation omitted]
$$ \frac{\partial^2 b_{i,k}}{\partial s_j \partial s_l}   + \frac{\partial^2 b_{j,l}}{\partial s_i \partial s_k} - \frac{\partial^2 b_{i,l}}{\partial s_j \partial s_k} -  \frac{\partial^2 b_{j,k}}{\partial s_i \partial s_l}  +\frac{1}{2} \sum_{\alpha, \beta} (p_{\alpha, j,l}\, p_{\beta, i,k} -p_{\alpha, i,l}\, p_{\beta, j,k}) \frac{\gamma_{\alpha \beta}}{B} =0 \quad (I) $$

 \noindent Hence   the functions $b_{i,j}$ must satisfy equations (I) whenever $\sum_{ij} b_{ij} ds_ids_j$ can be transformed into the form $ \sum_i (dx_i)^2$. Let us denote the left-hand side of Eqs. (I) by
   $$(ij, kl).$$}
  \end{quotation}

   In (I), $p_{\alpha,j,l}$ is twice a Christoffel symbol of the first kind, $B$ is the determinant of $(b_{ij})$ and the $\gamma_{\alpha\beta}$ are its cofactors, so that $\gamma/B$ is the inverse matrix. The expression for $(ij, kl)$, the left-hand side of (I), which Riemann derived as an integrability condition, is in fact the full-fledged Riemann curvature tensor in an arbitrary coordinate system. This is an essential point that was missing in his Habilitation Lecture. Using modern notation,
    it can be shown that 
$$R_{ijkl}= \frac{1}{2}\, (ij, lk).$$
The factor of $\frac{1}{2}$ and the switch of indices are not essential. Riemann himself was aware of the connection between the quantity $(ij, kl)$ and the curvature of space.  In fact toward the end of the Commentatio    he  makes a  passing  but quite important comment on  this relation. This observation  must have alerted his readers to the importance of Commentatio for geometry and the curvature of space:

\begin{quotation}

\noindent {\it ``These investigations can be illustrated by a geometrical example which, although unusual, will be a useful addition.
The expression $ \sqrt{\sum_{ij} b_{ij} ds_ids_j}$  can be regarded as a line element in a more
general space of $n$  dimensions extending beyond the bounds of our intuition. But if
in this space all possible shortest lines are drawn from the point $(s_1, s_2, \dots, s_n)$
with first-order variations of $s$ given by  $\alpha ds_1 + \beta \delta s_1: \alpha ds_2 + \beta \delta s_2: \dots :\alpha ds_n + \beta \delta s_n, $ 
 where $\alpha, \beta $ denote any quantities, then these lines will form a surface
which can be visualized in the space of our common intuition. Thus expression
(III) will then be a measure of the curvature of this surface at the point $(s_1, s_2, \dots, s_n).$'' }

\end{quotation}

        Formula (III),  which Riemann alludes to in the above  passage,  is $$ -\frac{1}{2}\,\frac{\sum (ij,kl)(ds_i\delta s_j-ds_j\delta s_i)(ds_k\delta s_l-ds_l\delta s_k)}{\sum b_{ij}ds_ids_j\,\sum b_{ij}\delta s_i\delta s_j-\left(\sum b_{ij}ds_i\delta s_j\right)^2},$$
where the sum in the numerator runs over $i<j$ and $k<l$. It equals the sectional curvature of the plane spanned by $ds$ and $\delta s$: it is the expression of sectional curvature in terms of the curvature tensor. Using a modern notation,   it  is the formula
$$ K(\Pi )=\frac{ \langle R(u,v)v,u\rangle }{\|u\wedge v\|^{2}},$$
where $\Pi$ is  any two-dimensional subspace of the tangent space and $u, v$ are linearly independent vectors in $\Pi$.

\medskip

   Thus while Riemann does not  settle the equivalence problem in its most general form in his Commentatio, the paper is important because it is where, for the first time, an expression for the Riemann curvature tensor in an arbitrary coordinate system appears. To understand the transformation properties of quantities like $(ij, kl)$  was one of the main motivations for Ricci to develop his absolute differential calculus, or tensor analysis as we call it now.

\medskip

The equivalence problem for Riemannian metrics, and more generally for quadratic differential forms, attracted the attention of several mathematicians in the 1860s,  perhaps even independently of Riemann's work. In this regard we should mention the work of  the German mathematicians  Elwin Bruno Christoffel (1829-1900)\endnote{Christoffel EB. \"{U}ber die Transformation der homogenen Differentialausdrücke zweiten Grades, J. reine angew. Math. 70
(1869): 46-70. } and Rudolf Lipschitz (1832-1903). In his papers Christoffel  developed the transformation properties of quadratic differential forms under general coordinate transformations and highlighted their  tensorial property.  He noticed that  the usual differentiation is not a tensorial  operation  and introduced  {\it covariant derivatives} as a remedy. He introduced the three-index   quantities
$$     \genfrac{[}{]}{0pt}{}{ij}{k} = \frac{1}{2} \left (g_{ik,j} + g_{jk,i} -g_{ij,k}\right ),    \qquad   \qquad  \genfrac{\{}{\}}{0pt}{}{ij}{k} = g^{kl} \genfrac{[}{]}{0pt}{}{ij}{l}, $$
(summation understood, and $g_{ij,k}:= \frac{\partial}{\partial x_k} g_{ij}$, etc.), now  called {\it Christoffel symbols of the first and second kind}, respectively.\footnote{Note that Christoffel's up and down indices do not conform to the  usual  rules of tensor analysis, which was established  later by Ricci and Levi-Civita.}  Today they are denoted by $\Gamma_{ij, k} $  and $\Gamma^k_{ij}$. He also derived Riemann's formula (I) for the curvature tensor. At the end of his paper  he mentioned that the Habilitation Lecture of Riemann is related to his work but he did not mention Commentatio.  The work of Riemann  and Christoffel paved the way for the beautiful tensor analysis of Ricci which he developed starting in the 1880s. With Ricci's work and his subsequent joint paper with his student Levi-Civita, local differential geometry in the sense of Riemann found  a suitable algebraic language. We come back to this point in more detail in the next section.  

\medskip 
As for Riemann's claim that curvature determines the metric up to isometry, this problem was solved locally by Christoffel in 1869, and the result proved in the form now used, through parallel transport,  by \'Elie Cartan.  Its  generalization is now  called  the Cartan-Ambrose-Hicks theorem.\endnote{
The  Cartan-Ambrose-Hicks theorem is a fundamental result in  Riemannian geometry  that states that the local isometry class of a Riemannian manifold is completely determined by the  parallel transport of curvature tensors along geodesics. This theorem formalizes Riemann's idea in his Habilitation Lecture  that  curvature dictates the local structure of a Riemannian manifold.
Let \((M, g)\) and \((\tilde{M}, \tilde{g})\) be two  connected  Riemannian manifolds with real-analytic metrics. Suppose there is a  linear isometry  between the tangent spaces at two points:
\[
    \varphi: T_p M \to T_{\tilde{p}} \tilde{M}
\]
such that:

1. \(\varphi\) preserves the curvature tensor:

   \[
       \varphi \circ R_p = R_{\tilde{p}} \circ (\varphi, \varphi, \varphi),
   \]

   where \( R_p \) and \( R_{\tilde{p}} \) are the Riemann curvature tensors at \( p \) and \( \tilde{p} \), respectively.

2. \(\varphi\) also preserves the  covariant derivatives  of the curvature tensor:

   \[
       \varphi \circ \nabla^k R_p = \nabla^k R_{\tilde{p}} \circ (\varphi, \dots, \varphi) \quad \text{for all } k \geq 0.
   \]
Then, there exists a  unique local isometry  \( F: U \to \tilde{U} \) between neighborhoods \( U \subset M \) and \( \tilde{U} \subset \tilde{M} \) such that:
\[
    F(p) = \tilde{p}, \quad dF_p = \varphi.
\]
In the smooth case the hypothesis at one point is replaced by the requirement that parallel transport along the geodesics issuing from $p$ and $\tilde{p}$ intertwines the curvature tensors.
Thus, the theorem asserts that if two Riemannian manifolds have the  same curvature tensor and its covariant derivatives at corresponding points, then they are  locally isometric.
The theorem is crucial in  differential geometry and global analysis, as it connects  curvature data  with  geometric rigidity.
For example, if two Riemannian manifolds of the same dimension have the same constant sectional curvature, then by the theorem they are locally isometric to each other, and to a space form (Euclidean, spherical, or hyperbolic space), since all derivatives of the curvature tensor vanish.}

\vskip 0.5cm

\begin{figure}[H]
\begin{center}
\includegraphics[scale=0.5]{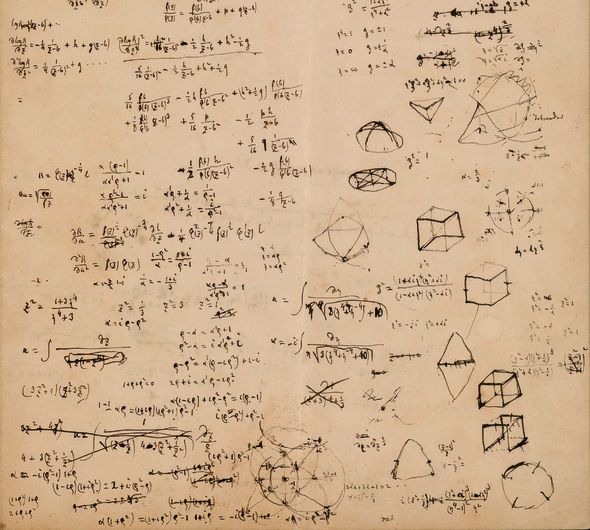}\\
\end{center}
\caption{Extract from a manuscript  of Riemann  on minimal surfaces
(Niedersächsische Staats- und Universit\"atsbibliothek G\"ottingen).}
\end{figure}

\section{Geometry after Riemann}

\begin{quote}

 {\it ``The theory of gravitation will not find its way
into my colleagues' heads for a long time yet,
no doubt. Only one, Levi-Civita in Padua, has
probably grasped the main point completely,
because he is familiar with the mathematics
used. But he is seeking to tamper with one of the
most important proofs in an incessant exchange
of correspondence. Corresponding with him is
unusually interesting; it is currently my favourite
pastime.''} \\
― Albert Einstein\endnote{Albert Einstein's letter to a friend in Zurich (p. 111,  {\it Einstein's Italian Mathematicians}). Quoted in Rowe's review of the book.}

\end{quote}

It took many years and the work of many mathematicians to  develop and put Riemann's  highly imaginative new ideas on space and  geometry on a solid foundation.   A new theory,  {\it tensor analysis},  had to be created and many new concepts had to be defined.  Proofs had to be gradually polished and refined to reach a mathematically satisfactory status. In this section our goal is to briefly highlight some of the developments directly inspired by Riemann's work. We shall discuss: 

\begin{enumerate}

\item  Riemann's impact on the development of non-Euclidean geometry  and its relationship to a  rival theory of space and geometry pursued in Germany under the influence of Helmholtz, Killing, Klein and Lie. This rival theory, which is based on group theory,  is  summarized by Felix Klein in his  {\it Erlangen Program}.

\item  The development of tensor analysis and local differential geometry by Ricci and Levi-Civita.

\item Global issues that were only briefly touched upon by Riemann, especially the concepts of topological space and manifold. A satisfactory definition of a topological space was given by Hausdorff and others, and the modern definition of a manifold was anticipated by Hermann Weyl for Riemann surfaces, given abstractly by Veblen and Whitehead in 1931-1932, and in its most general form by Hassler Whitney in 1936. Beyond what we discuss here, this pursuit of global understanding led Henri Poincar\'e to invent the field of \textit{algebraic topology} through his seminal \textit{Analysis Situs}, providing the tools to classify these intricate spaces.

\end{enumerate}

Let us look at  the first item.    
The non-Euclidean geometry of Gauss-Bolyai-Lobachevsky  was originally developed by them in a synthetic axiomatic manner  without a concrete model.  It  remained to find a concrete  model for this geometry in which all axioms would hold.  This of course was important, among other things, to show the  consistency of its axioms. As  it  turned out, such a model can be found among   two-dimensional complete  Riemannian spaces of constant  negative curvature.  Beltrami was the first to realize this fact. An example was given in Riemann's lecture.  In fact, Section 4 of Part II  of Riemann's text is devoted to spaces of constant curvature in any dimension. There he gives the local form  of the metric tensor for spaces of constant sectional curvature. And this is the only explicit metric, besides the Euclidean one, that Riemann writes down in his lecture:

\begin{quotation} 
\noindent {\it ``In a flat $n$-fold extent the total curvature is zero at all
points in every direction; it is sufficient, however (according
to the preceding investigation), for the determination of
measure-relations, to know that at each point the curvature is
zero in
$\frac{1}{2} n (n - 1)$ independent surface directions.
Manifoldnesses whose curvature is constantly zero may be treated
as a special case of those whose curvature is constant.  The
common character of those continua whose curvature is constant
may be also expressed thus, that figures may be viewed in them
without stretching.  For clearly figures could not be arbitrarily
shifted and turned round in them if the curvature at each point
were not the same in all directions.  On the other hand, however,
the measure-relations of the manifoldness are entirely determined
by the curvature; they are therefore exactly the same in all
directions at one point as at another, and consequently the same
constructions can be made from it: whence it follows that in
aggregates with constant curvature figures may have any arbitrary
position given them.  The measure-relations of these
manifoldnesses depend only on the value of the curvature, and in
relation to the analytic expression it may be remarked that if
this value is denoted by $\alpha$, the expression for the
line-element may be written}
\[ \frac{1}{1 + \frac{1}{4} \alpha \sum x^2}
      \sqrt{\textstyle \sum dx^2 }."\]

 \end{quotation}

  Read literally, vanishing of the curvature in $\frac12 n(n-1)$ chosen surface directions does not suffice for $n\ge3$; what holds is vanishing in all surface directions, that is, the vanishing of the curvature tensor. The above formula is  the expression of the metric    of an $n$-dimensional  space of constant sectional curvature $\alpha$  in a suitable local coordinate system. Riemann did not give any indications as to how he obtained this important formula, nor did he give a proof.  For $\alpha=-4$ and $n=2$ one obtains, up to a factor of 4,  the Poincar\'e metric for  the {\it disk model} of hyperbolic  geometry:
$$ ds^2 = 4 \frac{dx^2 +dy^2}{(1-x^2-y^2)^2}.$$
 We obtain a model for the  non-Euclidean geometry of Gauss-Bolyai-Lobachevsky, using the geodesics for this metric. One can show that geodesics are in fact either arcs of circles orthogonal to the boundary circle or diameters.
This of course immediately shows that  non-Euclidean geometry is consistent if Euclidean geometry is, and so if the real numbers are. 

Henri Poincar\'e's contributions to this model went far beyond merely analyzing its geodesics. He recognized a profound link between the rigid motions of this non-Euclidean disk (M\"obius transformations) and complex analysis. By studying the discrete groups of symmetries of the disk---which he named Fuchsian groups---Poincar\'e discovered a stunning, unforeseen connection between non-Euclidean geometry and number theory, specifically through the study of automorphic forms. 

Furthermore, building directly on Riemann's foundations, Poincar\'e (along with Paul Koebe) arrived at the celebrated \textit{uniformization theorem}. This theorem showed that every simply connected Riemann surface is conformally equivalent to either the plane, the sphere, or the non-Euclidean disk. Thus, the metrics of constant curvature were proven to be a universal feature of complex geometric analysis.

 We see that, in part thanks to this Riemann-Beltrami-Poincar\'e model and the subsequent unifications it inspired, the 2,000-year-old debate and the controversy surrounding non-Euclidean geometry---especially its consistency---were essentially brought to an end. This model also shows that what distinguishes Euclidean and non-Euclidean geometry is the issue of curvature, and that these geometries are just the simplest types of Riemannian geometry of spaces of constant curvature. This was a totally new point of view on the problem.

\medskip

\begin{figure}[H]
\begin{center}
\includegraphics[width=\textwidth]{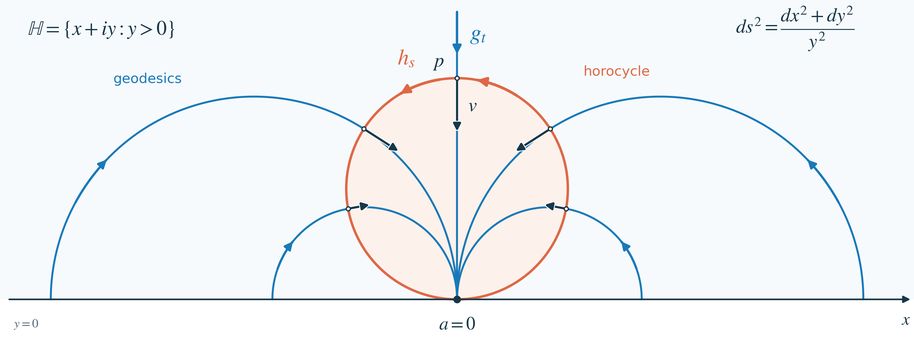}\\
\end{center}
\caption{Geodesic and horocycle flows in the Poincaré upper half-plane. The blue geodesics share the ideal endpoint \(a=0\), where the orange horocycle is tangent to the boundary. The geodesic flow \(g_t\) follows the blue curves toward \(a\), while the stable horocycle flow \(h_s\) moves along the orange circle, carrying the inward unit normal vectors indicated by the dark arrows. Both flows act on the unit tangent bundle \(T^1\mathbb H\); the picture shows their projections to \(\mathbb H\).}
\end{figure}

Closely related to the question of non-Euclidean  geometry   was   the more general problem of  describing all    {\it space forms} in the Erlangen Program. This at first seemed like a rival theory to Riemann's conception of space. But as it turned out, space forms can be  defined and classified using Riemann's geometry. In fact space forms are spaces of constant  curvature and as such  they constitute   a small, but very important,  portion of Riemannian spaces. Riemann had already alluded to this point in his lecture and had this to say:  

\begin{quotation}
\noindent {\it ``If we suppose that bodies exist independently of position,  the
curvature is everywhere constant, and it then results from
astronomical measurements that it cannot be different from zero;
or at any rate its reciprocal must be an area in comparison with
which the range of our telescopes may be neglected.  But if this
independence of bodies from position does not exist, we cannot
draw conclusions from metric relations of the great, to those of
the infinitely small; in that case the curvature at each point
may have an arbitrary value in three directions, provided that
the total curvature of every measurable portion of space does not
differ sensibly from zero.  Still more complicated relations may
exist if we no longer suppose the linear element expressible as
the square root of a quadric differential.  Now it seems that the
empirical notions on which the metrical determinations of space
are founded, the notion of a solid body and of a ray of light,
cease to be valid for the infinitely small.  We are therefore
quite at liberty to suppose that the metric relations of space in
the infinitely small do not conform to the hypotheses of
geometry; and we ought in fact to suppose it, if we can thereby
obtain a simpler explanation of phenomena.''} 
\end{quotation}

  Let us next explain a  major development in geometry,   the creation of tensor analysis, which was directly motivated by Riemann's work. As we saw in the last section,
the first steps in this direction were  taken by   Elwin Bruno Christoffel (1829-1900) around 1868, but the definitive work was done by
 Gregorio Ricci-Curbastro (1853-1925), usually known as  Ricci. Ricci should be regarded as the creator of tensor analysis, or {\it absolute differential calculus} ({\it calcolo differenziale assoluto}),  as it was originally called by him. The term tensor analysis seems to have been used first by Einstein   in his papers on the general theory of relativity. Ricci invented multi-index objects that under coordinate transformations behaved in a special way, similar to transformation rules for vectors and covectors.

\vskip 0.5cm

\begin{figure}[H]
\begin{center}
\includegraphics[height=205bp]{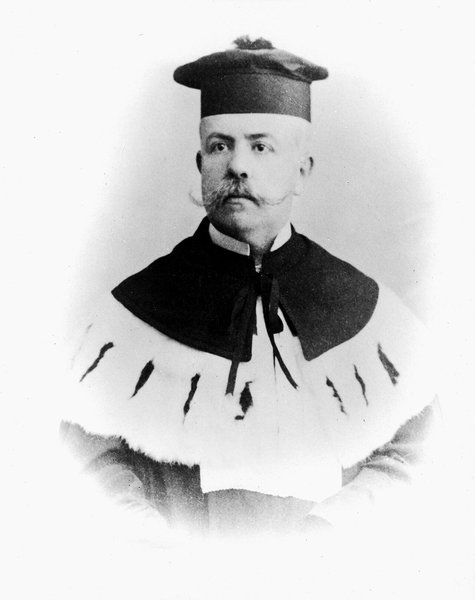}
\end{center}
\caption{Gregorio Ricci-Curbastro (1853-1925). Photograph of about 1900, Wikimedia Commons, CC BY 4.0.}
\end{figure}

In 1900,   Ricci and his  former student  Tullio  Levi-Civita (1873-1941) co-authored a  groundbreaking paper  {\it M\'ethodes de calcul
diff\'erentiel absolu et leurs applications},  in which
they gave  a clear and systematic account of Ricci's absolute differential calculus, which is now known as tensor calculus. This was  the  main paper from which  Einstein learned    tensor calculus and the differential geometry of Riemann on the  way to his  formulation of the general  theory of relativity. Mathematically one can say local differential geometry reached a satisfactory status with this paper.  
In the preface to his own book on tensor calculus, which he published years later, Levi-Civita gave a brief account of the chain of events that led to his collaboration  with Ricci and the  publication of their joint 1900 paper:

\begin{quotation}
\noindent {\it ``Riemann's general metric and a formula of Christoffel constitute the
premises of the absolute differential calculus. Its development as a
systematic branch of mathematics was a later process, the credit for which
is due to Ricci, who during the ten years 1887-1896 elaborated the theory
and worked out the elegant and comprehensive notation which enables it to
be easily adapted to a wide variety of questions of analysis, geometry, and
physics.

Ricci himself, in an article published in Volume XVI of the Bulletin des
Sciences Math\' ematiques (1892), gave a first account of his methods, and
applied them to some problems in differential geometry and mathematical
physics. Later on other interesting applications, made by himself or his
students (to which group I had the privilege of belonging), suggested the
desirability of preparing a general account of the whole subject, including
methods, results, and a bibliography. This was the origin of the memoir
`M\'{e}thodes de calcul diff\' erentiel absolu et leurs applications', which was
compiled by Professor Ricci and myself in collaboration, on the courteous
invitation of Klein, and appeared in Volume 54 of Math. Ann. (1901) [first issue 1900].''}\\
---From the preface to the first (Italian) edition of {\it The Absolute Differential Calculus (Calculus of Tensors)} by Tullio Levi-Civita, Rome, 1923.  
\end{quotation}

    Motivated   by  the example of  tangents  of  curves and differentials of functions,  and the way they transform under change of coordinates, they defined multi-index objects now called  covariant and contravariant tensors and tensors of mixed type having both covariant and contravariant indices.  They defined algebraic operations like addition, multiplication, raising and lowering of indices and contraction of tensors.
Following Christoffel, they defined the {\it covariant derivative} of a tensor.  For example, for a tensor field $X_{rs}$, its covariant derivative is defined as

$$ X_{rst} =\frac{\partial X_{rs}}{\partial x_t}  -\sum_{q=1}^n \left [ \genfrac{\{}{\}}{0pt}{}{rt}{q}X_{qs} + \genfrac{\{}{\}}{0pt}{}{st}{q}X_{rq}   \right],$$ 
where  $\genfrac{\{}{\}}{0pt}{}{ij}{k}$  is the Christoffel symbol of the second  kind, defined via the metric tensor as
$$ \genfrac{\{}{\}}{0pt}{}{ij}{k} =\frac{1}{2}  \sum_{l=1}^n g^{kl}\left (g_{il,j} + g_{jl,i} -g_{ij,l}\right ).$$

\medskip

Ricci went on to define in 1904 the {\it Ricci tensor}, also known as the  {\it Ricci curvature},   as a contraction of the Riemann curvature tensor\footnote{“Direzioni e invarianti principali in una variet\`a qualunque,” Atti Reale Ist. Veneto 63, pt. 2 (1903-04).}
$$ \text{Ric}_{ij}:  = R^k_{ikj},$$
or, in a more modern coordinate-free notation, as
$$ \text{Ric}(X, Y)= \text{Trace}(Z \mapsto R(Z, X)Y).$$
The Ricci tensor  is  a symmetric 2-tensor and Ricci's motivation was to take its eigenvalues and eigenvectors, with respect to  the metric tensor, as principal curvatures and principal directions of a general  Riemannian manifold.  As mentioned in the  section  on Gauss, Ricci borrowed these names from Euler's principal curvatures of embedded surfaces in Euclidean space, though his are intrinsic. Principal curvatures and principal directions introduced by Ricci seem to be rarely used in Riemannian geometry.
The Ricci tensor,   on the other hand, proved to be a fundamental concept  in  physics and geometry in  quite unexpected ways. This started with Einstein's general theory of relativity as we try to explain next. 

\medskip 

Einstein presented  his special theory of relativity in a paper he published in 1905. Einstein's derivation was based on two postulates. The first postulate is that the laws of physics are the same in all inertial frames of reference. Einstein's second postulate is that the speed of light  is  the same in all inertial frames.   The theory was put on a  beautiful geometrical  basis by the German mathematician Hermann Minkowski (1864-1909)  in 1907. In Minkowski's  formulation, spacetime is a four-dimensional affine space endowed with a pseudo-Euclidean metric of signature $(1, 3)$. The group of symmetries  of this spacetime is the Poincar\'e group and the laws of physics should be invariant under the action of the Poincar\'e group. Apparently Einstein at first was not very sympathetic to this formulation by Minkowski and thought of  it as  an inessential luxury.  But he changed his mind when he confronted the problem of gravity. Let us recall that
Newton's law of universal gravitation
$$F= G \frac{m_1 m_2}{r^2}$$
can be cast as a partial differential equation using the fact that the gravitational field $F$ (the force per unit mass) is  conservative.  Let us denote  its  potential by  $\phi$, so that 
$$ F = -\nabla \phi.$$ Using Gauss's divergence theorem one can  show that  the gravitational potential $\phi$ satisfies the  {\it Poisson equation} 
$$ {\nabla }^{2}\phi =4\pi G\rho,$$
where $\rho$ is the mass density and $G$ is Newton's gravitational constant. 
Now it is  clear that Poisson's  equation is not relativistically invariant, while it is indeed Galilean invariant. In other words it is a non-relativistic equation.  So the question for Einstein from 1907 was  to find  the relativistic analogues of the gravitational potential $\phi $ and the Poisson equation.

\begin{quotation}
\noindent {\it ``I occupy myself exclusively with the problem
of gravitation and now believe I will overcome
all difficulties with the help of a friendly mathematician here. But this one thing is certain:
that in all my life I have never laboured at all as
hard, and that I have become imbued with a
great respect for mathematics, the subtle parts of
which, in my innocence, I had till now regarded
as pure luxury. Compared with this problem,
the original theory of relativity is child’s play.''}\\
---From a letter written by Albert Einstein to his close friend and fellow physicist Arnold Sommerfeld in 1912. 
\end{quotation}

In 1913, Einstein, collaborating with his mathematician friend Marcel Grossmann, published the ``Entwurf'' paper (``Outline of a Generalized Theory of Relativity and of a Theory of Gravitation''). In this work, they proposed gravitational field equations that were \emph{not} generally covariant, that is, not invariant under arbitrary differentiable coordinate transformations (diffeomorphisms). Einstein believed that fully covariant equations would not yield physically meaningful solutions, particularly because he thought they couldn't recover Newtonian gravity in the appropriate limit.

\medskip

Historians of Einstein's Zurich notebook trace this rejection to several difficulties. In 1912-1913 Einstein had examined candidate field equations built from the Ricci tensor, but he could not see how to recover the Newtonian limit from them, nor how to reconcile them with the conservation of energy and momentum. Late in 1913 he added his ``hole argument'', which seemed to show that no generally covariant field equations at all could be admissible. Since the covariant derivative of the metric tensor vanishes,

\[ \nabla_\mu g_{\nu\lambda} = 0, \]

a property known as \emph{metric compatibility}, generally covariant field equations for the metric have to be built from its curvature.

\medskip

However, this perspective changed by late 1915. In November 1915 Einstein returned to field equations built from the Ricci tensor, which he had already examined in the Zurich notebook, and recognized that the curvature of spacetime, captured by the Riemann curvature tensor and its contractions (the Ricci tensor and scalar curvature), provided the necessary structure for gravitational field equations. This realization led to the formulation of the Einstein field equations:

\[ R_{\mu\nu} - \frac{1}{2} g_{\mu\nu} R = \kappa T_{\mu\nu}, \]
where $R_{\mu\nu}$ is the Ricci tensor, $R$ the scalar curvature, $T_{\mu\nu}$ the energy-momentum tensor and $\kappa=8\pi G/c^4$.
These equations are generally covariant and successfully reduce to Newtonian gravity under appropriate conditions.

\medskip 

This episode highlights the interplay between mathematical formalism and physical intuition in the development of general relativity. Einstein's initial rejection of general covariance was rooted in physical reasoning, but further mathematical insight revealed that general covariance was not only possible but essential for a consistent theory of gravitation.

      \vskip 0.5cm

\begin{figure}[H]
\begin{center}
\includegraphics[scale=0.9]{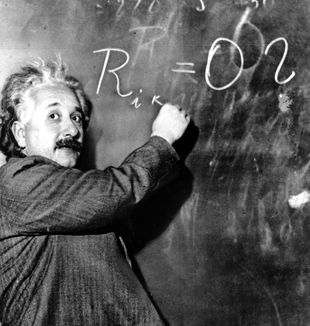}\\
\end{center}
\caption{Einstein at the blackboard: Ricci-flat spaces. Photo: Associated Press, 1931.}
\end{figure}

On the geometry side,  the Ricci tensor is an indispensable tool of modern geometry. For example,  Perelman's proof of the Poincar\'e conjecture is based  on  Hamilton's Ricci flow  equation
$$ \frac{\del}{\del t} g_{ij}= - 2\, \text{Ric}_{ij}. $$

As for Levi-Civita, we should mention   his work on {\it parallel transport} on general manifolds in 1917, and especially his formulation and proof of the so-called fundamental theorem of (pseudo-)Riemannian 
geometry: for a pseudo-Riemannian metric there is a unique torsion-free connection on the tangent bundle which is compatible with the metric.    His parallel transport is the one given by this connection, hence its name, the {\it Levi-Civita connection}; the theorem itself was stated in this form later, with the notions of Weyl and Cartan.    The notion of parallel transport, or equivalently of an affine  connection, made it clear that to define the curvature of space  one does not need a Riemannian metric. Curvature can be defined directly in terms of affine connections represented in coordinate systems by Christoffel symbols. 
This paved the way for the connection and curvature formalism on vector bundles and more generally fiber bundles in the years that followed.

\begin{figure}[H]
\begin{center}
\includegraphics[scale=0.6]{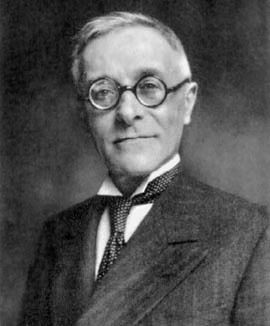}
\end{center}
\caption{Tullio Levi-Civita (1873-1941). Photograph from the 1920s, public domain.}
\end{figure}

%Let us now briefly discuss how notions of  topological space  and manifold gradually emerged from Riemann's lecture. 
%As we saw earlier,  Riemann had a very clear idea  of    {\it abstract sets} and their importance in  building  his intrinsic %differential geometry. He also had an  intuitive, although less  precise, notion of {\it topology}, and  {\it topological %space}.   For him this would provide  an abstract   setting where  one can talk about continuous functions without any reference to an ambient Euclidean space. He saw these notions as preliminary concepts one must introduce before the manifold concept is introduced via coordinate charts.  This also allowed him, and this is a very important point,  to conceive the topology of space as a whole and as an important invariant of the  space. An invariant that  should be thought as quite distinct from his metric invariants like curvature.  And only then one can discuss his infinitesimal line element and measure relation on a manifold.  
       %The precise and final definition of a topology and a topological space was only reached, as a result of collective %works of many mathematicians over several decades,  in Hausdorff's work in 1920's. Hausdorff finally defined a  %topological space as a set in which some subsets, called open sets, are distinguished and   satisfy the axioms of a %topological space.  This general notion of topology and topological space is the basis over which all  of modern %geometry and analysis is built. 

 \medskip

  Finally we would like to point out that the modern-day definition of a manifold,  and a clear distinction  between topological manifolds and smooth manifolds and a distinction between different types of smooth manifolds depending on the degree of  differentiability  were finally arrived at in the work of Hassler Whitney.\endnote{Hassler Whitney, {\it Differentiable Manifolds},
Annals of Mathematics, Second Series, Vol. 37, No. 3 (1936), pp. 645-680. This paper gave one of the first systematic and rigorous formulations of differentiable manifolds,
atlases and coordinate charts,
differentiable structures,
and differentiable maps between manifolds.
Whitney also proved foundational embedding and approximation results that became cornerstones of differential topology.} Weyl’s 1913 book  {\it Die Idee der Riemannschen Fl\"{a}che} ({\it The Concept of a Riemann Surface})
already contains a very modern manifold viewpoint for Riemann surfaces, though not yet the fully general modern abstract manifold formalism.

\vskip 1cm

\begin{figure}[H]
\begin{center}
\includegraphics[scale=0.4]{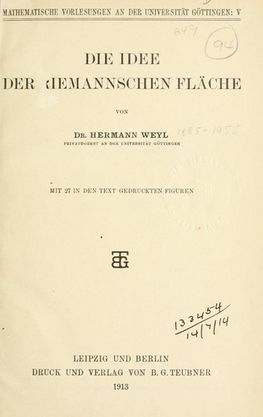}\\
\end{center}
\caption{The first edition of Hermann Weyl's {\it The Concept of a Riemann Surface} in 1913.}
\end{figure}

The concept of a topological space, while quite general, ultimately proved insufficient to meet the demands of algebraic geometry over  arbitrary fields. In order to define an appropriate cohomology theory for algebraic varieties, known as \'etale cohomology, Alexandre  Grothendieck introduced a significantly broader extension of the notion of a topological space, which he termed a {\it site}.  A Grothendieck topology is a structure imposed on a small category $\mathcal{C}$, allowing the objects of   $\mathcal{C}$ to behave analogously to the open sets of a traditional topological space. A category together with a choice of Grothendieck topology is called a site. A site gives rise to a topos, the topos of sheaves of sets over the site. Every Grothendieck topos arises in this manner, but different sites can give rise to the same topos.

\section{Enter Weyl}

\begin{quote}
\noindent {\it ``Here I must admit your ability in physics. Your earlier theory with $g'_{ik}= \lambda g_{ik}$ was  pure mathematics and unphysical.  Einstein was justified in criticizing and scolding. Now the hour of your revenge has arrived.''} \\
― Wolfgang Pauli\endnote{Pauli's reaction  to Weyl's 1929 paper, Electron and Gravitation, in W. Pauli, Wissenschaftlicher Briefwechsel, Vol. I: 1919--1929, p. 518. Springer-Verlag,
1979. Translated  by L. O’Raifeartaigh and  quoted in The Dawning of Gauge Theory,  p. 120.}
\end{quote}

Hermann Klaus Hugo Weyl (Elmshorn, Germany 1885 - Z\"{u}rich, Switzerland  1955) was a mathematician, theoretical physicist and philosopher. It is generally believed that he is one of the  few  mathematicians of the 20th century whose contributions to physics had  a significant and long-lasting impact on the subject. Weyl got his PhD from  G\"{o}ttingen
 University in 1908 under the supervision of David Hilbert with a thesis on spectral theory of singular integral equations. The years 1900-1910 were  the years during  which Hilbert and his many students developed the modern spectral theory of operators on a Hilbert space from scratch. This early interest in analysis and spectral theory always remained with Weyl, but soon after his thesis he focused his attention on  many different areas of pure mathematics and physics and made significant contributions to all of them. This includes his work on equidistribution of numbers, asymptotic distribution of eigenvalues of Laplacians on bounded domains and spectral geometry, theory of Riemann surfaces, general relativity theory, quantum mechanics, structure and representation theory of compact Lie groups, and philosophy of mathematics. Weyl was also a master expositor of ideas at the highest level and published many  influential books, including {\it The Concept of a Riemann Surface}; {\it Space-Time-Matter};  {\it The Theory of Groups  and Quantum Mechanics};  {\it Symmetry};   {\it Philosophy of Mathematics and Natural Science}; and  {\it The Classical Groups}. Weyl is indeed one of the best representatives of the G\"{o}ttingen school of mathematics, which extended  with remarkable continuity from its early days with  Gauss, through Dirichlet and Riemann, to its culmination in Klein and Hilbert's era. An era which  sadly  ended in 1933 when the Nazis came to power and started to purge Jewish academics.

\medskip

Our interest in Weyl in this book is twofold: firstly  as the founder of the subject of {\it spectral geometry}, and secondly  as the architect of the {\it principle of  gauge  invariance}.  The latter is a natural extension of Riemann's work in geometry. We shall  discuss Weyl's work on spectral geometry in detail in a later chapter. So for  now let us see how Weyl was led to the principle of gauge invariance by his  philosophical pondering on the history of geometry.  

\medskip 
 Gauge invariance and gauge theory  for abelian groups, specifically for the multiplicative group of positive real numbers (the group of scales),   were  proposed for the first time in a paper of Hermann Weyl in 1918  in which  he tried to unify the electromagnetic and gravitational forces.\endnote{Hermann Weyl, Gravitation und Elektrizit\"at. Sitzungsberichte Akademie der Wissenschaften
Berlin, 465-480 (1918).} Weyl's unification was rightly rejected by Einstein and other physicists, but his mathematical arguments for gauge invariance are   correct and  embody  a fundamental insight. As we shall see, the gauge invariance principle   came as a result of  philosophical musings  of Weyl on the development of geometry through history. That he thought he had found an application of the principle to  the problem of unification of gravitational and electromagnetic forces is only of secondary importance.  Nevertheless,    with the creation  of quantum mechanics in 1925-1926,  Weyl's idea found its correct place in physics and  since then has been in the tool bag of every theorist. Today, the principle  of   gauge invariance is an overarching principle  based on which   modern theories of physics, in particular   the {\it standard model of elementary particles}, are built.
Weyl himself returned to his gauge invariance principle in a quantum mechanical context in his landmark paper of
1929 and found  even  stronger evidence for its validity in the conservation of the electric charge.\endnote{Hermann Weyl,  Elektron und Gravitation.   Zeitschrift f\"ur Physik, 56: 330-352 (1929).}

\medskip 

The extension of the gauge invariance principle to non-abelian groups was first explored by Oskar Klein in 1938 and by Pauli in 1953, and later formulated systematically by Yang and Mills in 1954. Pauli, however, abandoned the idea because the resulting gauge theory appeared to predict massless gauge bosons, which at the time seemed incompatible with the short-range nuclear forces. This difficulty was eventually resolved through the Higgs mechanism, which allows gauge bosons to acquire mass through spontaneous symmetry breaking while preserving gauge invariance.
 It was  understood in the 1970s that the mathematics of classical gauge theory is essentially the same as the theory of connection and curvature on principal fiber bundles with a Lie group as the  structure group. 
This remarkable return of geometry to quantum physics is very much in the spirit of Weyl’s original ideas on gauge theory, which grew out of his attempt to extend Riemannian geometry in a way that would eliminate the notion of action at a distance by allowing length scales  to vary locally from point to point.

\medskip 

In this section we would like to trace back Weyl's original thinking on gauge theory  as a natural, and necessary, extension  
of Riemannian geometry. 
What is quite interesting  is to understand how Weyl arrived at the idea of gauge invariance while trying to correct and rid Riemannian geometry of  what he called ``the last element of geometry `at a distance'\,''. Weyl himself has explained his thought processes at length in his influential book, {\it Raum-Zeit-Materie} (Space-Time-Matter), first published in 1918.\endnote{Hermann Weyl, Space-Time-Matter. First English edition, Methuen, London (1922).}
    Without any doubt, this book is the deepest and most far-reaching analysis  of the ideas  of space,  time  and matter by 1918.   The book   was a bestseller as it went through four editions from 1918 to 1921!  In his book Weyl follows and presents in a modern language the development of geometry and notions of space and its relation to questions of physics from the time of Euclid to 1918.  Einstein's general theory of relativity and Maxwell's electrodynamics  figure prominently in the book. These two  fundamental theories of classical physics did not exist at the time of Riemann's lecture.   In fact we know that Riemann himself had tried to  create a unified theory of electricity, magnetism and light, without success:\footnote{Nevertheless he came close! This is well explained in the paper {\it Some Remarks
 on ``A Contribution to Electrodynamics" by Bernhard Riemann} by H. Goenner.}
\begin{quote}
{\it  ``I BEG to communicate to the Royal Society an observation
which brings into close connexion the theory of electricity
and of magnetism with that of light and of radiant heat. I have
found that the electrodynamic  actions of galvanic currents may
be explained by assuming that the action of one electrical mass
on the rest is not instantaneous, but is propagated to them with
a constant velocity which, within the limits of errors of observation, is equal to that of light. On this assumption, the differential equation for the propagation of the electrical force is the same
as that for the propagation of light and of radiant heat."} (Bernhard Riemann)\footnote{ Bernhard Riemann,  A contribution to electrodynamics,
Philosophical Magazine Series 4, 34:231, 368-372 (1867). This was written in 1858 (before Maxwell's theory)  and presented to the Royal Society of  G\"{o}ttingen but then withdrawn  by Riemann himself. }
\end{quote}
Most importantly, the book, in its third, fourth and fifth editions,    contains some original work of Weyl himself  published in two papers in 1918  on what he called {\it  Reine Infinitesimalgeometrie  (pure infinitesimal geometry)} and {\it Eichinvarianz (gauge invariance)} about which we shall say more soon.\endnote{Hermann Weyl, Reine Infinitesimalgeometrie.   Mathematische Zeitschrift volume 2, pages 384-411 (1918);   Hermann  Weyl, Gravitation und Elektrizit\"at. Sitzungsberichte Akademie der Wissenschaften
Berlin, 465-480 (1918).} Weyl's strong philosophical bent, his global vision of  mathematics and physics, his  poetic prose,  and  mastery of technical details  are  manifest in the book. These are in fact qualities that one can  recognize   in all of Weyl's writings. In his preface to the first edition of {\it Space-Time-Matter},  Weyl wrote:

\begin{quotation}

\noindent {\it ``At the same time it was my wish to present this great subject as an illustration of the intermingling of philosophical, mathematical, and physical thought, a study which is dear to my heart. This could be done only by building up the theory systematically from the foundations, and by restricting attention throughout to the principles.''}
\end{quotation}

\vskip 0.5cm

\begin{figure}[H]
\begin{center}
\includegraphics[scale=0.2]{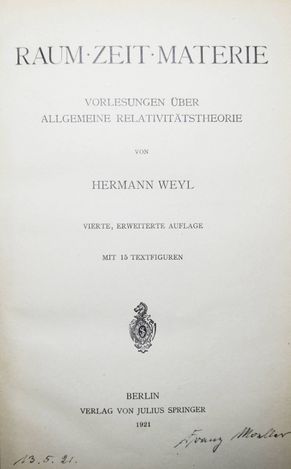}\\
\end{center}
\caption{ Space-Time-Matter, 4th German edition, 1921.}
\end{figure}

Weyl's fundamental thesis in this  book, and in his two aforementioned papers,  is the following. He sees the whole history of geometry as a gradual rejection of the principle  of {\it `action at a distance'} and its replacement  by local concepts, which he calls {\it infinitesimal geometry}.   Here `action at a distance' must be understood in a broad sense and not necessarily in its  physical  interpretation.  For example, the constancy of the  metric of a Euclidean space, according to Weyl, is physically and practically untenable as it  requires confirming that metrics at points wide apart can be compared and that they are  in fact the same.  In  the absence of further evidence,  Weyl contends,  this constant metric must be replaced by a Riemannian metric which a priori changes from one point to another. So we have Riemannian geometry.

\medskip

Weyl then observed that even Riemannian geometry, which dealt with the intrinsic properties of curved spaces, did not fully adhere to the principle of locality. Specifically, he noted that the scale of measurement, represented by the ``meter," remained constant, which he considered to be a remnant of the action-at-a-distance principle and inconsistent with physical reality. To address this, Weyl proposed his concept of ``pure infinitesimal geometry," which  generalizes  Riemannian geometry. Weyl's pure infinitesimal geometry was the first example of a gauge theory formulated on manifolds, about which we shall say more later in this section.

\medskip 

This is all nice and quite interesting since it came out of Weyl's   analysis of the problem of space and led to a new mathematical structure for geometry, extending Riemann's blueprint.  But equally   interesting is the connection that Weyl thought he had found between his  gauge theory and the unification of gravity and electromagnetism. This question of unification was without any doubt in the mind of many theorists like Einstein himself, who had just succeeded in  formulating   his general theory of relativity   based on pseudo-Riemannian geometry.  As we saw above, even Riemann had seriously thought about this question and had written a short  note on the subject. In Einstein's scheme, gravity is a manifestation of a  pseudo-Riemannian  metric, acting as the gravitational potential. This was the geometrization of gravity.  What Weyl arrived at, based on sheer philosophical reflection and the principle of gauge invariance, was that the electromagnetic force can  also be geometrized and in  fact  gravity cannot exist independently of  electromagnetism!  Let us quote Weyl:

\begin{quotation}
\noindent {\it ``The metric  allows the magnitudes of
two vectors to be compared, not only at the same point, but at any two arbitrarily
separated points. A true infinitesimal geometry should, however, recognize only
a principle for transferring the magnitude of a vector to an infinitesimally close
point and then, on transfer to an arbitrary distant point, the integrability of
the magnitude of a vector is no more to be expected than the integrability of
its direction. On the removal of this inconsistency there appears a geometry
that, surprisingly, when applied to the world, explains not only the gravitational
phenomena but also the electrical. According to the resultant theory both spring
from the same source, indeed in general one cannot separate gravitation and
electromagnetism in an arbitrary manner. In this theory all physical quantities
have a world-geometrical meaning; the action appears from the beginning as a
pure number. It leads to an essentially unique universal law; it even allows us
to understand in a certain sense why the world is four-dimensional.''}\\
---Hermann Weyl,  {\it Gravitation and 
Electricity}.\endnote{H. Weyl, Gravitation und Elektrizit\"at. Sitzungsberichte Akademie der Wissenschaften
Berlin, 465-480 (1918).}
\end{quotation}

Weyl’s profound idea that matter fields cannot exist independently of an accompanying force field,  namely a gauge 
field,  if one takes gauge invariance seriously, has become one of the central principles of modern physics. In Weyl’s original conception, the electromagnetic field appeared as a gauge field naturally associated with gravitation and inseparably linked to it through geometry. His goal was not merely to unify electromagnetism and gravity formally, but to eliminate the notion of action at a distance by extending Riemannian geometry so that length scales  vary locally from point to point.

\medskip

As we shall see, Einstein objected strongly to Weyl’s gauge principle, arguing that it would lead to physically unacceptable effects, such as a dependence of atomic spectra on the atoms' past histories. For a time, Weyl’s beautiful idea, to which he remained deeply attached, appeared to have been abandoned. The advent of quantum mechanics, however, changed the situation completely. In the quantum setting, gauge transformations acquired a new and natural interpretation as local phase transformations of the wave function, and Weyl’s gauge invariance principle reemerged in a far deeper and more successful form.

\medskip 

This revival ultimately led to the modern understanding of fundamental interactions. Electromagnetism, the weak force, and the strong force are now all described by gauge theories, with gauge symmetry serving as one of the deepest organizing principles in both physics and geometry. Indeed, gauge theory has profoundly reshaped vast areas of modern mathematics as well, including differential geometry, topology, representation theory, and noncommutative geometry.

\medskip

In retrospect, Einstein was in fact right in rejecting  Weyl's application of his principle to the gravitational field. Upon reading Weyl's paper, Einstein within a few days sent Weyl a postcard outlining his argument. Eventually they agreed to publish Weyl's paper unchanged, with a short postscript by Einstein and a response by Weyl. Let us read Einstein's postscript first:

\begin{quotation}
\noindent Postscript. A Remark by Mr. A. Einstein Concerning the Above Work

\noindent {\it ``\dots. Such a definition of the line-element $ds$ would become illusory only if the
assumptions concerning `standard lengths' and `standard clocks' were  not valid
in principle; this would be the case if the length of a standard rod (resp. speed
of a standard clock) depended on its history. If this were really so in Nature,
chemical elements with spectral-lines of definite frequency could not exist and
the relative frequency of two neighbouring atoms of the same kind would be
different in general. As this is not the case it seems to me that one cannot accept
the basic hypothesis of this theory, whose depth and boldness every reader must
nevertheless admire.''}\\

  \noindent{Author's reply}
 
  \noindent {\it ``I thank Mr. Einstein for giving me the opportunity of answering immediately the
objection that he raised. I do not believe, in fact, that he is correct. \dots  I do not believe that my
theory is in contradiction with this experimental situation (which is confirmed
by the existence of chemical elements for the atoms). It is to be observed
that the mathematical ideal of vector-transfer, on which the construction of
the geometry is based, has nothing to do with the real situation regarding the
movement of a clock, which is determined by the equations of motion.

The geometry developed here is, it must be emphasized, the  infinitesimal
geometry. It would be remarkable if in nature there was realized instead an
illogical quasi-infinitesimal geometry, with an electromagnetic field attached
to it. But of course I could be on a wild-goose chase with my whole concept;
we are dealing here with pure speculation; comparison with experiment is
an understood requirement. For this the consequences of the theory must be
worked out; I am hoping for assistance in this difficult task.''}

  \end{quotation}

  Years later, commenting on his 1918 and 1929 work, Weyl wrote:

  \begin{quotation} 
\noindent Postscript June 1955

\noindent {\it ``This work was the beginning of the attempt to construct a `unified field theory'
which was taken up later by many others---without conspicuous success as far
as I can see; as is well-known, Einstein himself was working at it until his death.
I completed the development of my theory in two papers (references omitted),
further in the 4th and above all in the 5th edition of my book Raum-Zeit-Materie.
In this development I gave preference to another principle---first for formal
reasons, then strengthened by an investigation of W. Pauli (Verh. dtsch. phys.
Ges. 21 1919).

The strongest argument for my theory seems to be this, that gauge-invariance
corresponds to the conservation of electric charge in the same way that coordinate-invariance corresponds to the conservation of energy and momentum.
Later the quantum-theory introduced the Schrödinger-Dirac potential  $\psi$ of the
electron-positron field; it carried with it an experimentally-based principle of
gauge-invariance which guaranteed the conservation of charge, and connected
 the $\psi$ with the electromagnetic potentials $A_i$ in the same way that my speculative
theory had connected the gravitational potentials $g_{ik}$  with the $A_i$, and measured
the $A_i$ in known atomic, rather than unknown cosmological, units. I have no
doubt but that the correct context for the principle of gauge-invariance is here
and not, as I believed in 1918, in the intertwining of electromagnetism and
gravity. Compare in this context my Essay (reference omitted): Geometry and
Physics."}\endnote{Weyl writes $\varphi_i$; we use the notation of this section.}

\end{quotation}

A Weyl structure on a manifold $M$  is the choice of a conformal class of metrics, denoted $C$, and, for each  metric $g \in C$, a 1-form $A$.    The pairs $(g,A)$ are related by the gauge transformations below.    So, unlike in Riemannian manifolds, where a metric is fixed, we have only a conformal class  of metrics,  all related by a conformal factor.  The conformal factor can change from point to point. The change of scale  is measured by integrating the  1-form $A$ along paths as we shall explain.  
 In Weyl's physical interpretation of 1918, any $g \in C$   represents   the gravitational  potential and the corresponding $A$ is the  electromagnetic potential, also known as the vector potential.  The {\it gauge group} is the multiplicative group of positive real numbers $\mathbb{R}_{+}^*$, the {\it group of scales},  and a {\it gauge transformation} is a smooth map 
$ \lambda : M \to \mathbb{R}_{+}^* $.
Gauge transformations act on pairs  $(g, A) $  by sending $(g, A) \mapsto (g', A')$ via 
$$ g'= \lambda \cdot  g, \qquad  A' = A - \frac{d \lambda}{\lambda}.$$
Given a path on $M$ connecting  points $p$ and  $q$, we can compare  squared lengths measured at $p$ to squared lengths measured at $q$: a squared length carried from $p$ to $q$ is multiplied by the {\it Weyl factor}
$$ e^{-\int_p^q A}.$$
The integral in the exponent depends on the choice of the path, as Weyl emphasized. It  can be shown that  if  $A$ is  integrable, that is, if the 2-form 
$ F=dA$  vanishes,   where 
 $$F_{\mu \nu}= \partial_{\mu} A_{\nu} -\partial_{\nu} A_{\mu},$$
 then, on a simply connected $M$, the Weyl factor is path independent.   
 Note that $F$ is gauge invariant in any case, that is,  under a gauge transformation, $F=F'$. In Weyl's own words: 
\begin{quote} 
{\it ``I call it the metric vortex. It is
the same, I believe, as what in physics one calls the electromagnetic field. It satisfies
the `first system of Maxwell's equations', 
$ d F= 0$.
We understand from this how Einstein through his  world
geometry, which mathematically follows Riemann, could only account for gravitation
but not for the  electromagnetic phenomena.''}\endnote{Hermann Weyl, Reine Infinitesimalgeometrie.   Mathematische Zeitschrift volume 2, p. 399 (1918).}
\end{quote}

\begin{figure}[H]
\begin{center}
\includegraphics[scale=0.4]{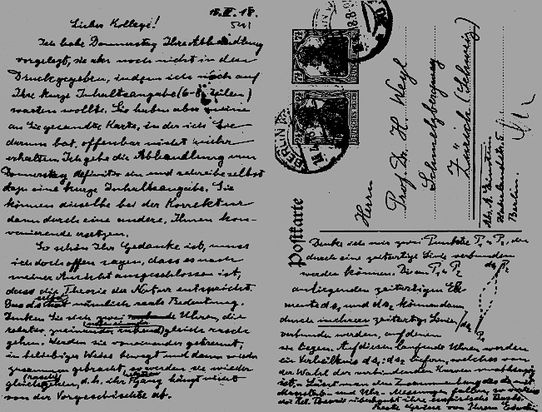}
\end{center}
\caption{ Einstein's postcard message to Weyl.}
\end{figure}

\begin{figure}[H]
\begin{center}
\includegraphics[width=220bp]{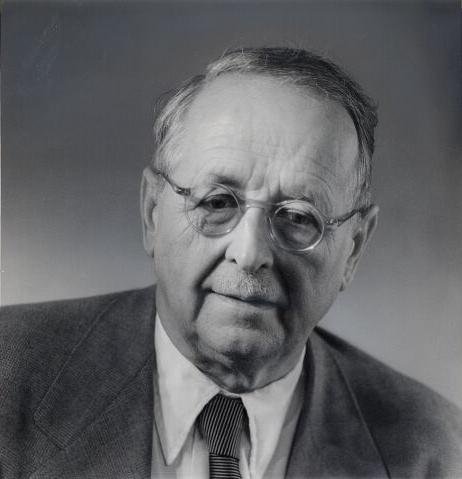}\\
\end{center}
\caption{Hermann Weyl. Photo: ETH-Bibliothek Z\"{u}rich, CC BY-SA 3.0.}
\end{figure}

In the same period, Weyl focused his attention on general relativity theory and the role of representation theory of Lie groups   in understanding the structure of the curvature tensor. In particular he introduced a new curvature tensor, the {\it Weyl tensor},  which is a conformal invariant.  Moreover, as he showed in 1921, a (pseudo-)Riemannian metric of dimension at least 4 is conformally flat if and only if its Weyl tensor vanishes. This should be compared with Riemann's Commentatio paper, which gives the curvature tensor and shows that its vanishing is necessary for a Riemannian metric to be (locally) Euclidean, the converse being stated by Riemann and proved later. Weyl's interest in classical Lie groups and invariant theory eventually led him to his grand work on  representation theory of compact Lie groups, on which he published four seminal papers   in 1925-1926.  Meanwhile Weyl's idea of gauge invariance found its proper place within the framework of the new quantum mechanics. In fact Fritz London in Germany (1927) and, independently, Vladimir Fock in Russia (1926) noticed that if we impose local gauge invariance for the wave function of the electron, $\psi (x)  \mapsto e^{i \theta (x)} \psi (x)$, the simplest way to preserve the form of the Schr\"odinger equation would be to introduce an electromagnetic field in the form of  a vector potential. That is, matter cannot exist without a gauge  field, which would be an electromagnetic field in the simplest case. 
Weyl himself  applied this idea in  his great paper of 1929, {\it Electron and Gravitation}, where he developed the {\it vierbein} formalism systematically, to bring spinors into general relativity, and showed how one can define a gauge theory with $U(1)$ gauge symmetry on a general manifold.

\medskip 
It is quite remarkable that Weyl did not extend his pioneering work to develop a gauge theory 
with a non-abelian gauge group, despite having all the essential mathematical tools. Given his deep understanding of differential geometry and gauge 
theory, he was well positioned to take this next step. Moreover, he was certainly aware of 
Heisenberg's isospin of 1932, which described the internal 
symmetries of the proton-neutron doublet in nuclear physics.
Had Weyl pursued this direction, there is little doubt that he would have uncovered the 
fundamental connection between the field strength (the force field) and the curvature of 
the gauge connection, a profound insight whose non-abelian form, the field strength $F=dA+g[A,A]$, later became the cornerstone of Yang-Mills 
theory in 1954. His failure to take this step remains one of the intriguing historical 
what-ifs of theoretical physics. The physics of the time, however, pointed away from a gauge theory, since the nuclear forces have a short range, and the non-abelian extension of gauge 
theory had to wait for Yang and Mills, who formulated it two decades later, 
revolutionizing our understanding of fundamental interactions.\endnote{In modern notation, the gauge field of the Yang-Mills paper of 1954 (vector potential) is a Lie-algebra-valued field:
\[
A_{\mu} = A_{\mu}^a T^a,
\]
where:
\begin{itemize}
    \item $A_{\mu}^a(x)$ are the gauge potentials (real functions),
    \item $T^a$ ($a = 1,2,3$) are the generators of the $\mathfrak{su}(2)$ Lie algebra, taken anti-Hermitian ($T^a = -\frac{i}{2}\sigma^a$ in terms of the Pauli matrices) and satisfying:
          \[
          [T^a, T^b] = \epsilon^{abc} T^c.
          \]
\end{itemize}
The \textit{field strength tensor} (curvature of the gauge field) is given by:
\[
F_{\mu\nu} = \partial_\mu A_\nu - \partial_\nu A_\mu + g [A_\mu, A_\nu],
\]
where $g$ is the coupling constant.
Expanding in the Lie algebra basis:
\[
F_{\mu\nu}^a = \partial_\mu A_\nu^a - \partial_\nu A_\mu^a + g \epsilon^{abc} A_\mu^b A_\nu^c.
\]
The action for pure $SU(2)$ Yang-Mills theory is:
\[
S = -\frac{1}{4} \int d^4x \, F_{\mu\nu}^a F^{\mu\nu a},
\]
where the \textit{field strength squared} is given by:
\[
F_{\mu\nu}^a F^{\mu\nu a} = -2\,\text{Tr} (F_{\mu\nu} F^{\mu\nu}).
\]
The \textit{Yang-Mills equations} are obtained by varying the action with respect to $A_\mu^a$:

\[
D^\mu F_{\mu\nu}^a = \partial^\mu F_{\mu\nu}^a + g \epsilon^{abc} A^{\mu b} F_{\mu\nu}^c = 0.
\]
Alternatively, using the \textit{covariant derivative}, we write them in a more symmetric form:
\[
D^\mu F_{\mu\nu} = 0,
\]
where the \textit{gauge-covariant derivative} is defined as:
\[
D_\mu F_{\alpha\beta} = \partial_\mu F_{\alpha\beta} + g [A_\mu, F_{\alpha\beta}].
\]
The \textit{Bianchi identity} follows directly from the definition of $F_{\mu\nu}$:
\[
D_{[\lambda} F_{\mu\nu]} = 0.
\]
Expanding in components:
\[
(D_{\lambda} F_{\mu\nu})^a + (D_{\mu} F_{\nu\lambda})^a + (D_{\nu} F_{\lambda\mu})^a = 0.
\]
Thus, the Yang-Mills equations can be concisely written as:
\[
D^\mu F_{\mu\nu} = 0, \quad D_{[\lambda} F_{\mu\nu]} = 0.
\]
These equations describe the \textit{dynamics} and \textit{internal consistency} of the non-abelian gauge field, generalizing Maxwell’s equations to the case of a self-interacting gauge field.}

% We cannot leave Weyl  without mentioning his conributions to neutrino physics and his role in predicting the existence of antimatter and in % particular the  positrons. In 1928, Paul Dirac formulated an equation that described the behavior of electrons incorporating both quantum 
% mechanics and special relativity. This equation, now known as the Dirac equation, predicted the existence of a particle with the same mass %as an electron but opposite charge.
 %In 1929, Weyl examined the solutions of the Dirac equation and realized that they possessed a unique symmetry property, now known as %Weyl symmetry. This symmetry implied the existence of massless particles, but at that time, it was uncertain how this could be reconciled %with experimental observations.
%In 1932, the British physicist Carl Anderson made a groundbreaking discovery while studying cosmic rays. He observed the tracks of %particles bending in a magnetic field, indicating the existence of particles with the same mass as an electron but opposite charge. These %particles were later named positrons, and Anderson's work provided the first experimental evidence of antimatter.

\section{Portrait of a   visionary mathematician}

\begin{quote}
{\it ``The paper submitted by Mr. Riemann bears conclusive evidence of the
profound and penetrating studies of the author in the area to which the
topic dealt with belongs, of a diligent, genuinely mathematical spirit of
research, and of a laudable and productive independence. The work is
concise and, in part, even elegant: yet the majority of readers might
well wish in some parts a still greater transparency of presentation. The
whole is a worthy and valuable work, not only meeting the requisite
standards which are commonly expected from doctoral dissertations, but
surpassing them by far."}\\
 ― Gauss\endnote{Gauss, in a report   recommending   Riemann's doctoral thesis, 1851. Quoted in:  ``From Riemann Surfaces
to Complex Spaces", Reinhold Remmert. }
\end{quote}

Georg Friedrich Bernhard Riemann was born  on September 17, 1826, in Breselenz, situated within the Kingdom of Hanover in Germany. 
Riemann was born into a family guided by the Lutheran faith. His 
 father, himself a pastor,  envisioned a path for his son within the confines  of religious service. 
However, destiny had a different trajectory in mind for young Riemann, whose mathematical prowess began to manifest itself at a very young age.
Riemann's journey into the world of academia took a decisive turn  with  his enrollment at the University of G\"ottingen in 1846. Here, amidst the scholarly atmosphere, he felt the pull of mathematics, drawing him away from the path his father had envisioned. Seeking to hone his mathematical skills further, Riemann went  to Berlin in 1847, where he took  advanced courses with  renowned mathematicians such as Jacobi, Eisenstein, and Dirichlet.

\medskip 

 Mathematics education in Berlin was far better than in G\"ottingen in those years. Upon returning to G\"{o}ttingen in the spring of 1849, Riemann  started working on  his doctoral thesis, focusing on complex function theory and introducing his groundbreaking notion of Riemann surfaces. Library records show that he studied Cauchy's papers on complex  analysis and residue calculus to prepare himself for the task. In his thesis, written under the supervision of Gauss,  Riemann  based  the  theory  of complex analytic functions on the so-called Cauchy-Riemann equations. 
 Riemann's thesis, defended in 1851,  laid the foundation for his future contributions to 
mathematics.\endnote{ Bernhard Riemann's 1851 doctoral thesis, titled
\begin{center}
\textit{Grundlagen f\"ur eine allgemeine Theorie der Functionen  einer ver\"anderlichen complexen Gr\"o{\ss}e}
\end{center}
(``Foundations for a General Theory of Functions of a Complex Variable''), laid the foundations of modern complex analysis and introduced the concept now called a Riemann surface.
Riemann observed that many complex functions, such as
\[
\sqrt{z}, \qquad \log z,
\]
are naturally multivalued when viewed on the complex plane. To resolve this difficulty, he introduced geometric surfaces obtained by gluing together several, or infinitely many, copies, or sheets, of the complex plane along branch cuts, thereby making these functions single-valued and analytic on the resulting surface.
Using this viewpoint, Riemann developed a geometric theory of analytic functions based on conformal mappings, harmonic functions, Dirichlet's principle, and the topology of surfaces. His thesis transformed complex analysis into a geometric theory and became one of the foundational works of modern mathematics.}

\medskip

\begin{figure}[H]
\begin{center}
\includegraphics[scale=0.8]{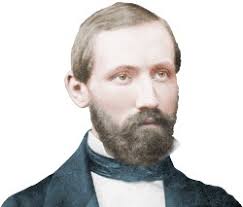}
\end{center}
\caption{ Student Riemann. }
\end{figure}

\medskip

To secure a place for himself in academia, Riemann had to prepare a Habilitation Thesis and give a Habilitation Lecture. He submitted his Habilitation Thesis on the theory of trigonometric series at the end of 1853. This was  a major contribution.   
What are  now called the Riemann integral and the Riemann-Lebesgue lemma were  first defined and proved in this paper. In 1854 he gave his legendary Habilitation Lecture, which we discussed at length in this chapter. Fulfilling these two requirements, Riemann could become a Privatdozent in G\"{o}ttingen,  a  lecturer who    would  be paid by students attending his lectures. This was not a professorial job. In the months before the lecture, Riemann had also become an assistant to the physicist Wilhelm Weber; after it, in the autumn of 1854, he began delivering lectures as a Privatdozent on partial differential equations with applications to physics.

\medskip
In 1855 Gauss died and his chair was filled by Dirichlet, who was called from Berlin. Dirichlet was fond of Riemann and supported him in any way he could. He was also instrumental in attracting Riemann to questions in analytic number theory. Another influence on Riemann was Weber, who was an expert on electromagnetism and whose seminars  and lectures Riemann attended during 
  his student years and later. This unusual interest in questions both in pure mathematics and in applied mathematics and physics is a rare  characteristic trait in Riemann. When Dirichlet died in 1859, the university decided to look no further for an external candidate and filled  his position with Riemann. Riemann finally  could have some peace of mind and modest financial security with which he was also supporting his large family. 
Riemann's paper ``On the Number of Prime Numbers Less Than a Given Magnitude'' (1859) was written on the occasion of him being elected to the Berlin Academy. In this paper  he introduced the Riemann zeta function, a complex analytic function that provides deep insights into the distribution of prime numbers. Riemann's hypothesis regarding the zeros of the zeta function is one of the most important problems in mathematics and continues to drive research in number theory.   He married   Elise Koch  in 1862 and they had a daughter together. Riemann's health began to decline following an attack of pleurisy in July 1862, leading to his eventual demise on July 20, 1866.

\medskip

\medskip 
Riemann was first and foremost an analyst. In his papers he shows an amazing command of complex analysis and residue calculus, Fourier analysis and trigonometric series, asymptotic analysis,  potential theory,  and partial differential equations. He applied his skills to various problems in geometry, theory of abelian functions and theta functions, analytic number theory, and mathematical physics and applied mathematics. He was a rare combination of a mathematician with fertile imagination  and a virtuosity for  creating abstract mathematical concepts,  accompanied by  technical prowess.\endnote{Riemann's exceptional insight as an analyst, evident in his work on
complex analysis, partial differential equations, and Riemann surfaces,
is also illustrated by the function attributed to him by Weierstrass (see K.~Weierstrass,
\emph{\"Uber continuirliche Functionen eines reellen Arguments, die f\"ur
keinen Werth des letzteren einen bestimmten Differentialquotienten besitzen},
in \emph{Mathematische Werke}, vol.~II,
Mayer \& M\"uller, Berlin, 1895, pp.~71--74)
\[
R(x)=\sum_{n=1}^{\infty}\frac{\sin(n^2x)}{n^2}.
\]
Continuous everywhere but differentiable only on a countable dense set,
this deceptively simple series reveals how far continuity can lie from
smoothness. Although the function is not literally nowhere differentiable, its
differentiability was fully understood only more than a century
later, a striking illustration of Riemann's
instinct for identifying subtle phenomena whose resolution would
challenge subsequent generations of analysts.} 

\medskip

Is there a   thread running through Riemann's work? An idea around which we can see all his work gradually emerging? The problem is that Riemann's work is so diverse and varied that it  makes it hard to say there is a common thread to all his work. 
Yet we can say that central to Riemann's oeuvre is the intricate interplay between the theory of holomorphic functions and the profound insights he gleaned into the nature of their singularities and the way these singularities  interact with the global issues at hand. His seminal paper on the zeta function stands as a testament to his mastery of complex analysis; in it he boldly extended Euler's zeta function  to  the complex domain, 
with many dividends. For example,   his  celebrated proof of the functional equation for the zeta function (his second proof in fact)  using the modularity property of theta functions  became a blueprint  for the study of L-functions, their analytic continuation,   and their profound connections to number theory.
In his doctoral thesis, Riemann went much  deeper than his predecessors like Cauchy  into the realm of complex analysis, weaving together strands of potential theory  and the elegant concept of Riemann surfaces. This seminal work not only laid the groundwork for the theory of algebraic functions but also yielded the celebrated Riemann mapping theorem, a jewel in the crown of mathematical analysis whose complete proof would challenge generations of mathematicians for decades to come.
Beyond the function theory of the plane, Riemann's genius shone brightly in his magnum opus on abelian functions, where he extended the theory of  elliptic functions and the work of Abel  and Jacobi  with a virtuosity unmatched in his time. His groundbreaking insights into the algebraic properties of these functions and the theory of theta functions  paved the way for the development of Hodge theory and modern algebraic geometry and laid the foundation for the profound connections between algebra, topology,  and analysis that continue to develop  in  contemporary mathematics.

\medskip

\begin{figure}[H]
\begin{center}
\includegraphics[scale=0.8]{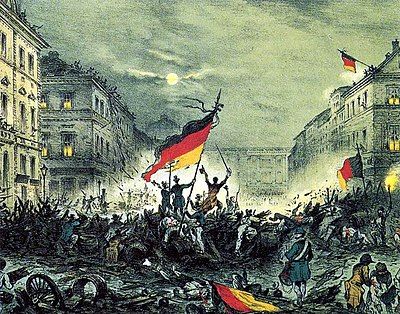}\\
\end{center}
\caption{ Berlin, German revolution of 1848-1849. Student Bernhard Riemann stood on the side of the royalists, while some of his teachers like Jacobi and Eisenstein had  liberal or republican  sympathies.  }
\end{figure}

Despite his short life, Riemann's impact on mathematics was monumental. His contributions spanned a wide spectrum, ranging from the abstract realms of pure mathematics to the practical applications of mathematical principles in the applied sciences. The depth and breadth of his ideas serve as a testament to his unparalleled genius, leaving an enduring legacy that continues to shape the mathematical landscape for generations to come.
Tragically, Riemann's brilliant mind was silenced prematurely by the ravages of tuberculosis, claiming him on July 20, 1866, at the age of 39. His final days were spent in Italy, a land where he found solace and where he now rests, leaving behind a legacy that immortalizes his name in the history of mathematics.

\begin{quote}
{\it ``On 28th June he arrived at Lake Maggiore, where he lived in the Villa
Pisoni in Selasca near Intra. His strength soon failed him and he himself clearly felt that his end was drawing near, but even on the day before his death he was working quietly under a fig-tree, filled with a great joy looking out over the beautiful landscape, on his last, and alas unfinished work. His life ended very peacefully, without any struggle or fear of death; it seemed as though he were following with interest the separation of the soul from the body. His wife had to give him bread and wine; he asked her to give his greetings to those he loved at home and said to her: kiss our child. She recited the Lord's Prayer, but he could no longer speak; at the words `forgive us our trespasses'  his eyes looked upwards, she felt his hand in hers grow colder, and after a few breaths his pure and noble heart ceased to beat. The religious sense which had been implanted in his paternal home remained with him throughout his life, and he served, though in a different way, the same God. With the greatest piety he avoided disturbing others in their beliefs; a daily self-examination in the sight of God was, in his expressed opinion, an important religious principle."}\footnote{Richard Dedekind, The Life of Bernhard Riemann.}
\end{quote}

  \begin{figure}[H]
\begin{center}
\includegraphics[scale=0.6]{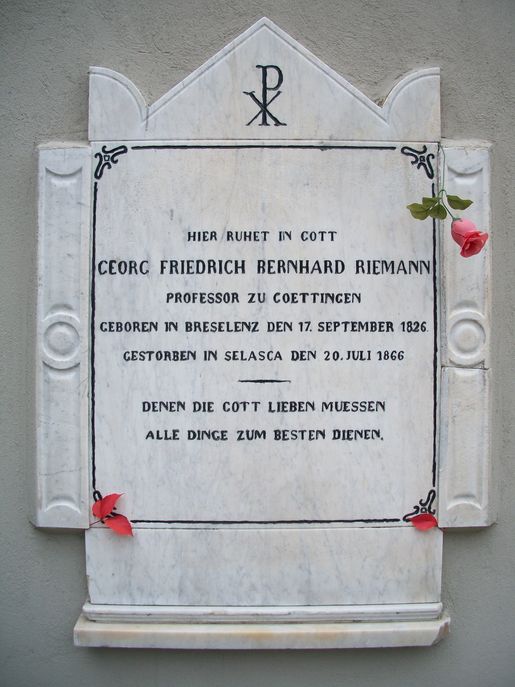}
\end{center}
\caption{Riemann's tombstone in Biganzolo in Piedmont, Italy.}
\end{figure}

In modern German orthography, this epitaph reads:

\begin{quote}

\textit{Denen, die Gott lieben, müssen alle Dinge zum Besten dienen.}

\end{quote}

Translated into English, it means:

\begin{quote}

\textit{To those who love God, all things must work together for good.}

\end{quote}

This sentence adapts a verse of the Bible, in the New Testament, Romans 8:28. It is rendered in Latin (from the Vulgate) as:

\begin{quote}
{\it Diligentibus Deum omnia cooperantur in bonum.}
\end{quote}

% In a modern English version, such as the English Standard Version (ESV), it appears as:

This brief section has not attempted to enumerate and discuss all of Riemann’s
mathematical works.
There is in fact an excellent source that we can recommend to our readers. Following his death, Riemann's close friend and fellow student, Richard Dedekind, wrote  what is considered the most authoritative biography of Riemann. It is a short account which was published in the first edition of Riemann's collected works in 1876. This biography offers invaluable insights into Riemann's life and academic journey. Dedekind, who himself was a student of Gauss and witnessed Riemann's academic progression from student to professor at the University of G\"{o}ttingen, provides a comprehensive account of Riemann's life.  Attending many of Riemann's lectures, including those on the theory of abelian functions, Dedekind played a significant role in documenting Riemann's scholarly pursuits. Later in his career Dedekind, in collaboration with Heinrich Weber,   cast  Riemann's analytic results  on the theory of abelian functions and Riemann surfaces in algebraic terms and built a  theory of algebraic functions, and their famous {\it function field-number field} analogy  based on that. This in turn played a decisive role in the development of algebraic number theory and arithmetic geometry in the 19th and 20th centuries.  This is all based on Riemann's majestic memoir {\it Theorie der Abel'schen Functionen}, which he published in Crelle's  Journal in 1857. Here he put all results of Abel and Jacobi on abelian functions and theta functions  in  the geometric framework of Riemann surfaces for the first time, and went far beyond. Complex analysis on Riemann surfaces and  potential theory combined with topological arguments were Riemann's primary tools. Among  many results in this memoir, we mention an inequality that 
soon after was  completed to an equality by Gustav  Roch, now  called the {\it Riemann-Roch  theorem}. 

\begin{quote}
{\it ``I am surely one of the most knowledgeable persons about this subject; mainly because
I had the good fortune (in 1923) to learn it directly
from Riemann’s memoir, which is one of the greatest pieces of mathematics that has ever been written; there is not a single word in it that is not of
consequence."} \\
---Andr\'e Weil\endnote{A. Weil, letter to Simone Weil, March 1940, translated by Martin H. Krieger, Notices of the AMS 52 (2005), 334-341.}

\end{quote}

By propagating and extending Riemann's ideas  and  his approach to mathematics, Dedekind and Felix Klein   became messengers for Riemann.  While Riemann may have known of Dedekind's lectures on Galois theory, as far as we can tell there is no  mention of Galois  in Riemann's papers or correspondence.

\medskip

%Bernhard Riemann was not simply a mathematician; he was a visionary whose intellectual curiosity and boundless %imagination propelled him to explore the deepest mysteries of mathematics. From his groundbreaking work on  the foundations of geometry to his profound insights into the distribution of prime numbers. He challenged centuries-old notions of space and paved the way for the development of new geometrical frameworks that would later find application in Einstein's theory of general relativity.
%His investigations into the properties of the Riemann zeta function opened new vistas in number theory, inspiring countless mathematicians to explore the depths of prime number theory and the mysteries of the zeta function's zeros.
%Riemann's contributions spanned a wide range of mathematical fields, leaving an indelible mark on the discipline for %generations to come. His legacy is a shining beacon of inspiration for all who seek to unlock the mysteries of the %universe through the power of mathematics.

 \newpage
\theendnotes
\setcounter{endnote}{0}

\chapter{Spectrum}

\label{Spectrum}

The etymology of the word {\it spectrum}  and its initial adoption into the lexicon of physics, later extending into mathematics, reveal  fascinating insights into the interconnectedness of these two disciplines. In hindsight, we now recognize  {\it spectrum}  as one of the most aptly chosen terms in the history of both subjects, a serendipitous linguistic creation.
However, for its original proponents, Newton in physics and  much later Hilbert (after Wirtinger, 1897) in mathematics, the full extent of this interconnectedness was far from evident.  As we will explore in Chapter~\ref{quantumtheory}, it was only with the development of quantum mechanics by Heisenberg and Schrödinger in 1925-1926 that the intimate relationship between Hilbert's concept of the   spectrum of linear operators  and Newton's spectrum of light became apparent.

\medskip 
In this chapter, our aim is to provide a concise overview of the emergence of spectroscopy in the 19th century, highlighting how the challenges 
it presented, such as understanding blackbody radiation and the emission and absorption lines of gases, ultimately led to  the development of quantum mechanics. Additionally, we will touch upon how the quest for a deeper comprehension of Planck's blackbody radiation formula played a major role in the creation of spectral geometry as a mathematical field in 1911 by Hermann Weyl. However, our narrative begins much earlier, with Newton's seminal experiments with color and light between 1666 and 1671. So, let us start our story  from there.

\section[Let there be  spectrum: Isaac Newton and the visible light spectrum]{Let there be  spectrum: Isaac Newton and the visible light spectrum\sectionmark{Isaac Newton and the visible light spectrum}}
\sectionmark{Isaac Newton and the visible light spectrum}

\begin{quotation}
\noindent {\it ``Sir, TO perform my late promise to you, I shall without further ceremony acquaint you, that in the beginning of the Year 1666 (at which time I applyed my self to the grinding of Optick glasses of other figures than Spherical,) I procured me a Triangular glass-Prisme, to try therewith the celebrated Phaenomena of Colours.''}\\
― Isaac Newton\endnote{From Newton's paper: {\it A Letter of Mr. Isaac Newton, Professor of the Mathematicks in the University of Cambridge; Containing His New Theory about Light and Colors: Sent by the Author to the Publisher from Cambridge, Febr. 6. 1672; In Order to be Communicated to the R. Society. Phil. Trans. 6, 3075-3087.}}
\end{quotation}

The term {\it spectrum}  comes  from  a Latin word  meaning  image, specter, ghost, or  apparition. Its introduction into scientific discourse is credited to Isaac Newton in his 1672 paper on optics, as referenced above.\endnote{Ibid.} Newton used the term to describe the band of colors formed by sunlight after passing through a prism. This marked the inception of a word that would become indispensable in science, proving itself to be of enduring significance and consequence.

 \vskip 1cm

\begin{figure}[H]
\begin{center}
\includegraphics[height=300bp]{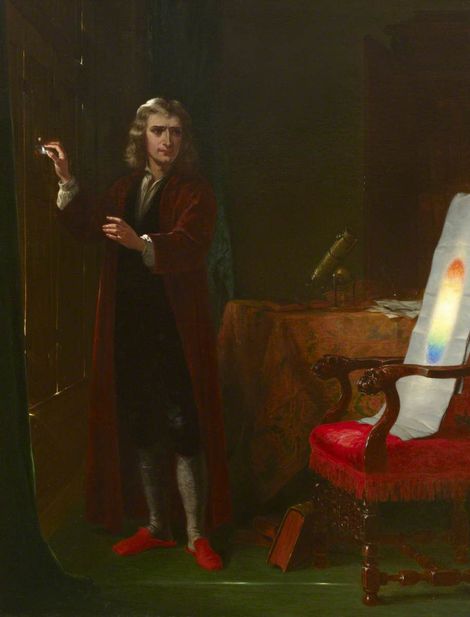}\\
\end{center}
\caption{Isaac Newton and the color spectrum. Painting in the style of John Adam Houston, College of Optometrists, London.}
\end{figure}

\vskip 0.7cm

\begin{figure}[H]
\begin{center}
\includegraphics[scale=0.3]{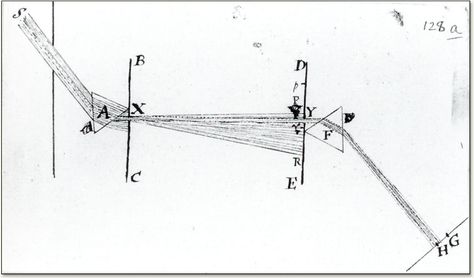}\\
\end{center}
\caption{From Newton's 1672 Philosophical  Transactions paper. A ray of light is decomposed by the first prism and then reconstituted into white light by the second. }
\end{figure}

\vskip 0.7cm

\begin{figure}[H]
\begin{center}
\includegraphics[scale=0.3]{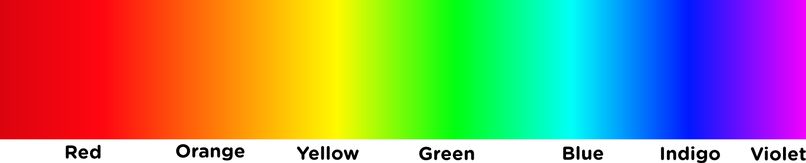}\\
\end{center}
\caption{The seven primary colors of Newton.}
\end{figure}

Newton's paper of 1672 on optics was  a major achievement  and established Newton   as a leading scientist well before his work on mechanics and   the  universal law of gravitation,  or his mathematical works,    were made public.   In this  paper  he reports on  experiments on light and color he conducted between 1666, after the plague had forced him to leave Cambridge in 1665,   and 1671.  The prevailing theories of light at the time of Newton, either Aristotelian  or Cartesian, assumed that white light is the purest type of light and indecomposable. Descartes held the view that different colors are modifications of white light, produced when it is refracted or reflected. Contrary to these long-held  views,  Newton showed that sunlight can be decomposed into various  colors of the spectrum  and these colors  in turn can be composed to form  white light. He showed that   colors are intrinsic properties of the light and they vary continuously across the spectrum, as the refrangibility does.  He identified seven types of primary  colors: red, orange, yellow, green, blue, indigo, and violet, in analogy to  the seven notes of the musical scale.

\begin{figure}[H]
\begin{center}
\includegraphics[scale=0.17]{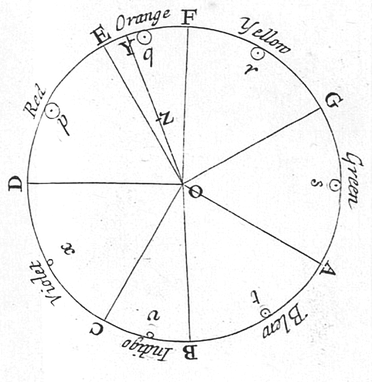}
\end{center}
\caption{Newton's color-sound wheel from his {\it Opticks} (1704).}
\end{figure}

In his reply to Hooke in the Philosophical Transactions of November 1672, Newton states Hooke's vibration hypothesis in the form he found compatible with his own theory, and there compares the phenomena of light and color to sound and music:  

\begin{quotation}

 \noindent {\it ``\dots the agitated parts of bodies, according to their several sizes, figures, and motions, do excite vibrations in the ether of various depths  or bignesses, which, being promiscuously propagated through that medium to our eyes, effect in us a sensation of light of a white colour; but if by any means those of unequal bignesses be separated from one another, the largest beget a sensation of a red colour, the least or shortest of a deep violet, and the intermediate ones of intermediate colours; much after the manner that bodies, according to their several sizes, shapes, and motions, excite vibrations in the air of various bignesses, which, according to those bignesses, make several  tones in sound: that the largest vibrations are best able to overcome the resistance of a refracting superficies, and so break through it with least refraction; whence the vibrations
of several bignesses, that is, the rays of several colours, which  are blended together in light, must be parted from one another by refraction, and so cause the phenomena of prisms,  and other refracting substances; and that it depends on the thickness of a thin transparent plate or bubble, whether a vibration shall be reflected at its further superficies, or transmitted; so that, according to the number of vibrations, interceding the two superficies, they may be reflected or transmitted  for many successive thicknesses. And, since the vibrations  which make blue and violet, are supposed shorter than those which make red and yellow, they must be reflected at a less thickness of the plate: which is sufficient to explicate all the ordinary phenomena of those plates or bubbles, and also of  all natural bodies, whose parts are like so many fragments of such plates.''}\endnote{{\it Phil. Trans. Vol. VII. p. 5088. Abr. Vol. I, p. 145. Nov. 1672.}}

\end{quotation}

\begin{figure}[H]
\begin{center}
\includegraphics[scale=0.35]{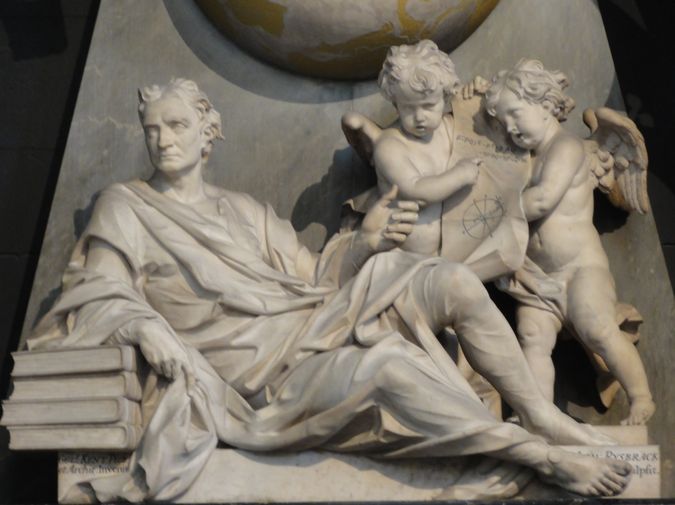}
\end{center}
\caption{In this Westminster Abbey monument, Newton is depicted resting on four of his great works, namely  Divinity, Chronology, {\it Opticks}, and the {\it Philosophiae Naturalis Principia Mathematica}, as if his intellectual legacy were the very pedestal beneath him.}
\end{figure}

Newton's magnum opus titled {\it Opticks: or, a treatise of the reflexions, refractions, inflexions and colours of light} was published in English in 1704. It is  Newton's second major book in physics  after his {\it Principia},  and one of the great works in natural philosophy. These two books are, however, very  different in their style and character. 
{\it Opticks}, unlike {\it Principia},  is first  and foremost a book of experiments and not of hypotheses, as Newton contends:   

\begin{quotation}
\noindent {\it ``My Design in this Book is not to explain the Properties of Light by Hypotheses, but to propose and prove them by Reason and Experiments: In order to which, I shall premise the following Definitions and Axioms.''}
\end{quotation}

Unlike {\it Principia}, which was initially published in  Latin in 1687, Newton's {\it Opticks} made its debut in English. A notable feature of this work is Newton's inclusion of queries at the end of the book. In these queries, Newton articulated  his thoughts and philosophical musings  on various physical and chemical phenomena, and in particular on the nature of light and the perception of color in the human brain, through insightful questions and observations.
One particularly intriguing query, the first in fact,  is about the bending of rays of light by nearby bodies, later read as foreseeing the gravitational bending of light:

\begin{quote}
 {\it ``Do not Bodies act upon Light at a distance, and by their action bend its Rays, and is not this action (caeteris paribus) strongest at the least distance?''} ({\it Opticks}, Qu. 1.)  
\end{quote}
  
  Remarkably, this idea  was eventually validated by Einstein's theory of general relativity and stands as one of the theory's most renowned and widely publicized predictions. The confirmation was made by  the 1919 British expeditions to the island of Pr\'{\i}ncipe, led by Sir Arthur Eddington, and to Sobral in Brazil, during a solar eclipse.  This groundbreaking verification garnered significant attention in the newspapers and is believed to have contributed to the elevation of Einstein's public standing.

\begin{figure}[H]
\begin{center}
\includegraphics[scale=0.4]{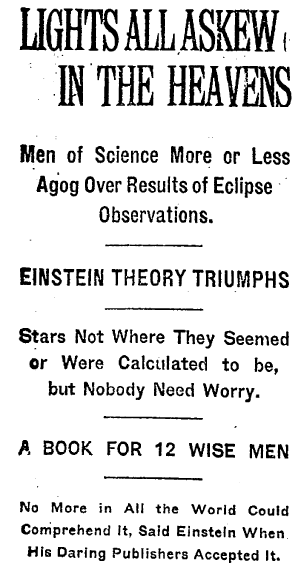}\\
\end{center}
\caption{On November 10, 1919, {\it The New York Times} reported evidence for Einstein’s prediction that the Sun bends light.}
\end{figure}

Here are a few other queries  from Newton's {\it Opticks}:

\begin{quotation}

\noindent {\it ``Do not several sorts of Rays make Vibrations of several bignesses, which according to their bignesses excite Sensations of several Colours, much after the manner that the Vibrations of the Air, according to their several bignesses excite Sensations of several Sounds? And particularly do not the most refrangible Rays excite the shortest Vibrations for making a Sensation of deep violet, the least refrangible the largest for making a Sensation of deep red, and the several intermediate sorts of Rays, Vibrations of several  intermediate bignesses to make Sensations of the several intermediate Colours?''} ({\it Opticks}, Qu. 13.)  
  
      \end{quotation}

\begin{quotation}

\noindent {\it ``May  not the harmony and discord of Colours arise from the proportions of the Vibrations propagated through the Fibres of the optick Nerves into the Brain, as the harmony and discord of Sounds arise from the proportions of the Vibrations of the Air? For some Colours, if they be view'd together, are agreeable to one another, as those of Gold and Indigo, and others disagree.''} ({\it Opticks}, Qu. 14.) 
   \end{quotation}

The last Query of Newton's \textit{Opticks} is Query 31 in the fourth edition of 1730. It is extraordinarily long and is not merely a short question, but rather a substantial essay occupying many pages. In modern editions it typically runs to roughly twenty to thirty pages, depending on formatting.
The Query begins with forces acting at a distance between particles and moves to chemical affinity and asks why certain substances preferentially combine with others, but it gradually expands into a sweeping speculative discussion touching on chemistry, forces between particles, heat, electricity, capillary action, fermentation, gravity, the ether, and even broader methodological and theological issues.

One of its most famous passages asks:
\begin{quotation}
\noindent {\it ``Have not the small Particles of Bodies certain Powers, Virtues, or Forces, by which they act at a distance, not only upon the Rays of Light for reflecting, refracting, and inflecting them, but also upon one another for producing a great Part of the Phaenomena of Nature?''} ({\it Opticks}, Qu. 31.)  
\end{quotation}

This passage became enormously influential because Newton was openly speculating about forces acting at a distance between particles, extending ideas far beyond optics itself.
Historically, Query 31 had a major impact on 18th-century chemistry, affinity theory, and natural philosophy, and many historians regard the later Queries of the \textit{Opticks} as a kind of research program for 18th-century physics and chemistry. In this sense, the Queries contain some of Newton's most speculative and far-reaching reflections on nature.

\medskip
      
      Some of these philosophical musings of Newton were eventually borne out and he was vindicated in this regard.  The full understanding of the phenomena of light and color, however, had to wait for major advances, including the wave theory   of light by Huygens, Young and Fresnel, Hamilton's geometric optics, the electrodynamics of Maxwell (which showed that light  consists of electromagnetic waves), quantum mechanics and finally quantum electrodynamics.  It’s fair to say that Einstein’s theory of photons restored and modernized the idea that light can behave as particles, validating part of Newton’s original insight that light rays are streams of small bodies, but within a radically different and more sophisticated framework, namely quantum theory.

   \bigskip

\begin{figure}[H]
\begin{center}
\includegraphics[scale=0.3]{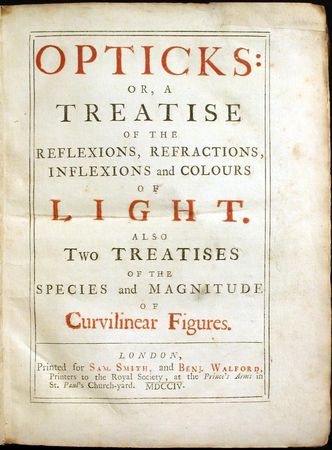}
\end{center}
\caption{The first edition of Newton's {\it Opticks: or, a treatise of the reflexions, refractions, inflexions and colours of light} (1704). }
\end{figure}

 \section{William Herschel  and  infrared radiation}
      
     Let us now revisit Newton's spectrum of visible light. Despite his groundbreaking work, there were aspects of the spectrum that eluded Newton's understanding. For instance, the intrinsic properties of colors, such as their associated wavelengths or frequencies, were not yet known. Additionally, the existence of the invisible spectrum beyond the violet and red ends, commonly referred to as the {\it ultraviolet} and {\it infrared} regions, respectively, was yet to be discovered. Furthermore, the presence of numerous enigmatic dark lines within both the visible and invisible portions of sunlight's spectrum remained a mystery. The discoveries that followed  were made possible by advancements in glassmaking technology and the development of high-quality measuring instruments, which facilitated new experiments. 

\medskip 
In this context, let us explore the remarkable discovery of the infrared segment of the sunlight spectrum by the German-born British scientist William Herschel (1738-1822). Herschel, renowned for his discovery of the planet Uranus, was also a talented musician. Although infrared and ultraviolet light are imperceptible to the human eye, Herschel devised a method to detect the infrared portion. In 1800, he  had the great idea  to measure the temperature variations across the sunlight spectrum. To his astonishment, he observed a progressive increase in temperature from violet to red light. Continuing his experiments, Herschel ventured beyond the red end, where visible light ceased, and found the temperature to be at its highest. This compelling evidence demonstrated that sunlight's spectrum extended beyond the visible range. Reflecting on his findings, Herschel pondered the nature of light and radiant heat, sparking further inquiry into their relationship.
Herschel conducted experiments on what he termed {\it calorific rays},  discovering that they exhibited properties of reflection and refraction akin to those of visible light. This segment of the light spectrum, now known as the infrared region, remains invisible to the naked eye.

\begin{figure}[H]
\begin{center}
\includegraphics[scale=0.5]{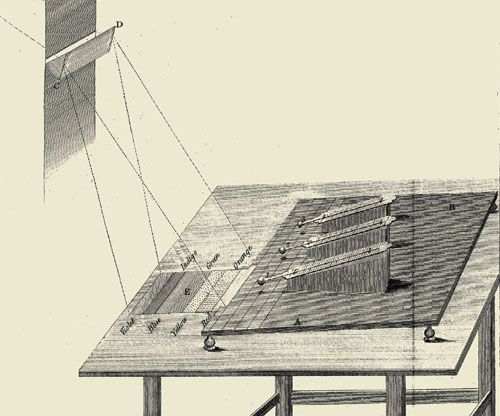}
\end{center}
\caption{Herschel measured the temperature of the spectrum and discovered the infrared rays in the invisible part of the spectrum.}
\end{figure}

          Inspired by Herschel's discovery of infrared  light, in 1801 the German chemist and physicist  Johann Wilhelm Ritter (1776-1810) looked for radiation beyond the violet end of the spectrum and succeeded in showing, by the blackening of silver chloride, that radiation exists in that part of the spectrum too.  These are the rays soon called {\it chemical rays}, which we now call the  {\it ultraviolet rays}.   The discoveries of Herschel and Ritter showed that there is much to be learned from the light spectrum and, as we shall see in the next section,  what they did was just the beginning!

\begin{figure}[H]
\begin{center}
\includegraphics[scale=0.25]{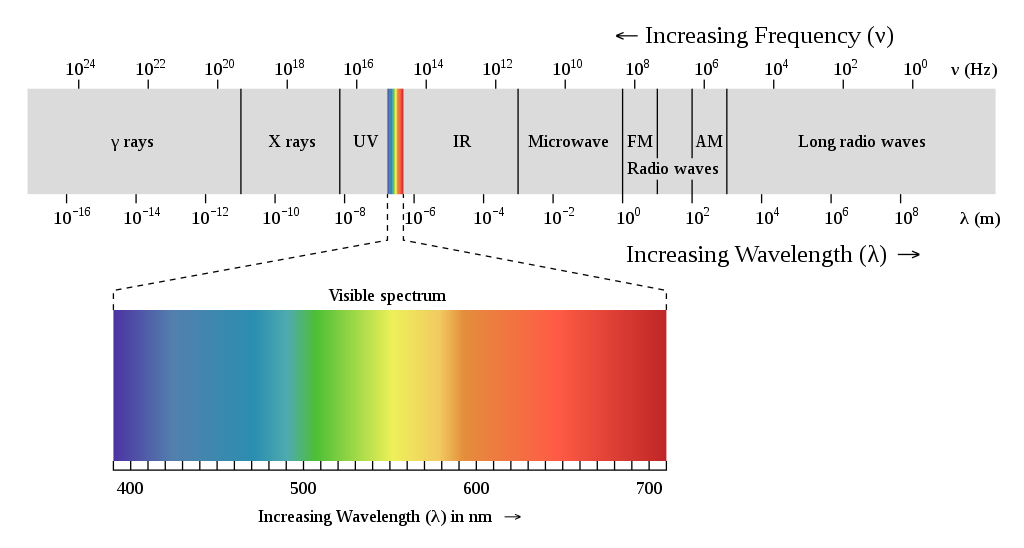}
\end{center}
\caption{Full electromagnetic radiation spectrum.}
\end{figure}

\section{Fraunhofer lines:   emission and absorption spectra}

Starting with the year 1802, a series of  dramatic new experiments and discoveries was made throughout the first half of the 19th century that enormously enhanced the understanding of electromagnetic radiation,  its spectrum, and the structure of matter as the source of this radiation.  
As we shall see, these new discoveries eventually led to the creation of the science of {\it spectroscopy} by Bunsen and Kirchhoff in 1859-1860. These discoveries were totally amazing. Thanks to this new science of spectroscopy, the  light from distant galaxies and stars, as well  as light emitted or absorbed by flames of gases and  solids, could be used to  infer  the chemical composition  of these objects. As a result, physics, chemistry, and astronomy found a new tool of unparalleled power and reach that transformed these subjects totally. 
For example, with a spectrometer,  the element helium was first discovered on the Sun and then was found on Earth!

\medskip

As valuable as spectroscopy was, it nevertheless posed some very serious  questions  for theoretical physics. Questions  that  eventually shattered  its foundations.   In fact,  at a theoretical level, understanding the nature of the spectral lines of various elements and molecules,  and the radiation spectrum from solid bodies  were two  of the main challenges  to  classical physics that resisted a satisfactory solution for many years: the blackbody spectrum until 1900, the spectral lines until Bohr (1913) and quantum mechanics (1925-1926).  Solving these challenges  eventually led to the creation of quantum mechanics and quantum  electrodynamics in the first half of the 20th century. Let us now give a brief account of these developments, starting from the early 19th century.

\medskip

In 1802  the British scientist   William  Wollaston (1766-1828) during his study of the solar spectrum discovered  seven  dark lines in 
the spectrum.\endnote{Wollaston, W. H. 1802, A Method of Examining Refractive and Dispersive Powers, by Prismatic Reflection.  Philosophical Transactions of the Royal Society of London 92, 365-380.} He did not pay much attention to these lines and their cause  and perhaps thought these dark lines just separated different parts of the spectrum.

\medskip

This early discovery of dark lines in the solar spectrum went largely unnoticed for 12 years. But things completely changed when  in 1814   
the German master glassmaker and scientist Joseph von Fraunhofer (1787-1826) independently  discovered  many  dark lines in the solar spectrum with much more precision thanks to his   better prisms and instruments. 
Fraunhofer was originally just interested in  finding  a good source of pure light for measuring the dispersive power of his glasses and he tried various sources.   He found that flames of different substances when viewed through a prism all share a common bright band in the yellow-orange region of the spectrum. He was curious to know if the same band appears in the Sun's spectrum or not. To his surprise he found many dark lines in  the Sun's spectrum and, even more, he found two particular dark lines that matched with flames' bright lines in the yellow-orange region! 
  Fraunhofer identified and cataloged  some 574 dark lines in the solar spectrum.  The most prominent of them he listed  alphabetically from A to H, to which K was added later.\endnote{Joseph Fraunhofer, 1814-1815, {\it ``Bestimmung des Brechungs- und Farbenzerstreuungs-Vermögens verschiedener Glasarten, in Bezug auf die Vervollkommnung achromatischer Fernröhre'' (Determination of the refractive and color-dispersing power of different types of glass, in relation to the improvement of achromatic telescopes), Denkschriften der Königlichen Akademie der Wissenschaften zu München (Memoirs of the Royal Academy of Sciences in Munich), 5 (1814-1815), 193-226.}}  The double lines that matched with flame lines were  called D,  now commonly known as {\it sodium D-lines} since they come from the element sodium  (see figures below). These dark lines are now known as {\it absorption lines} or, together, as the {\it absorption spectrum} of solar   light.   
  \medskip
 
   Fraunhofer went on and studied the spectra of light from fixed stars and found many dark lines in them. In some cases they had dark lines that  did not appear in the Sun's spectrum and vice versa. This showed that the source of most of the Sun's dark lines was not Earth's atmosphere. Fraunhofer's dark lines posed many challenges  to scientists of the first half of the 19th century: What is the origin of the dark lines and the mechanism behind them? Why do the D-lines appear? Now we know that most Fraunhofer dark lines are absorption lines created by the absorption of light in the colder outer atmosphere of the Sun. This was convincingly established by Kirchhoff in 1859.  In particular the appearance of the D-lines indicated  that sodium exists in the Sun's outer atmosphere. 
  Some years after Fraunhofer's work, in the early 1830s, the absorption dark lines were produced in a laboratory  on Earth by the Scottish scientist Sir David Brewster (1781-1868). In fact  Brewster   showed that by passing lamplight through  a colder gas before passing it through a prism, its continuous spectrum will be filled by many dark lines.

  \medskip

In 1849, the French physicist L\'{e}on  Foucault (1819-1868) showed  that absorption and emission lines at the same wavelength are  due to the same material.  During the 1860s  the Swedish physicist 
Anders  {\AA}ngstr\"om (1814-1874) measured   the wavelengths of the four visible lines of the emission spectrum of hydrogen. These  four numbers were  later shown by Balmer to follow a mathematical pattern, about which we say more later in this chapter. 
Meanwhile the debate on the nature of the emission and absorption lines and their relationship  was going on. 
By 1859,  Kirchhoff and  Bunsen had noticed that several Fraunhofer lines (lines in the solar spectrum) coincide with characteristic emission lines  in the spectra of heated elements. They concluded   that dark lines in the solar spectrum are caused by absorption by chemical elements in the  atmosphere of the Sun. This we shall follow more closely in the next section.

\begin{figure}[H]
\begin{center}
\includegraphics[scale=0.5]{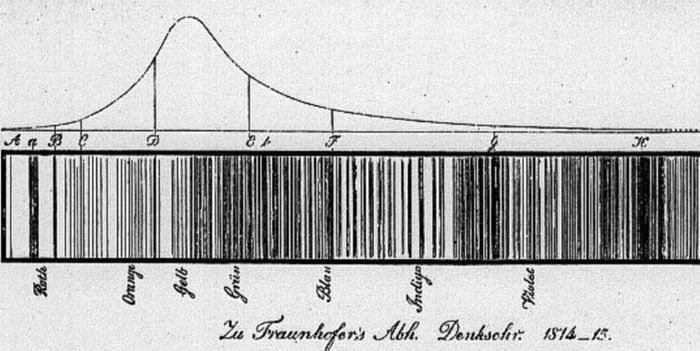}\\
\end{center}
\caption{Fraunhofer's drawing of dark lines. Notice the sodium D-lines in the orange-yellow region.}
\end{figure}

   \vskip 1cm

\begin{figure}[H]
\begin{center}
\includegraphics[scale=0.25]{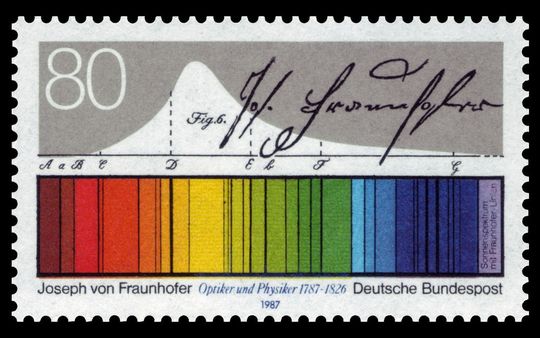}
\end{center}
\caption{German postage  stamp of 1987 for the bicentenary of Fraunhofer's birth, showing the solar dark lines.}
\end{figure}

\begin{figure}[H]
\begin{center}
\includegraphics[scale=1.5]{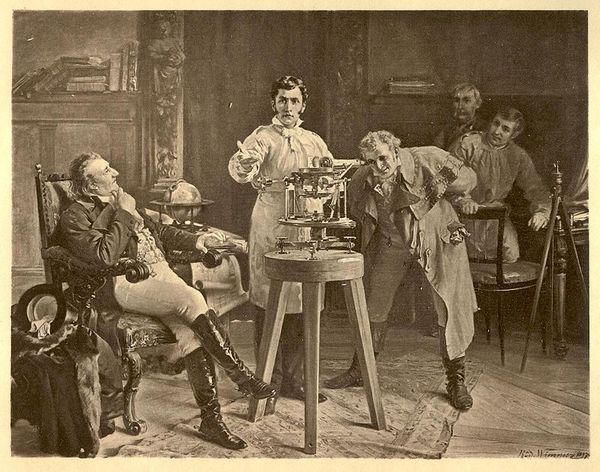}\\
\end{center}
\caption{Fraunhofer showing his   spectroscope.}
\end{figure}

\begin{figure}[H]
\begin{center}
\includegraphics[scale=0.25]{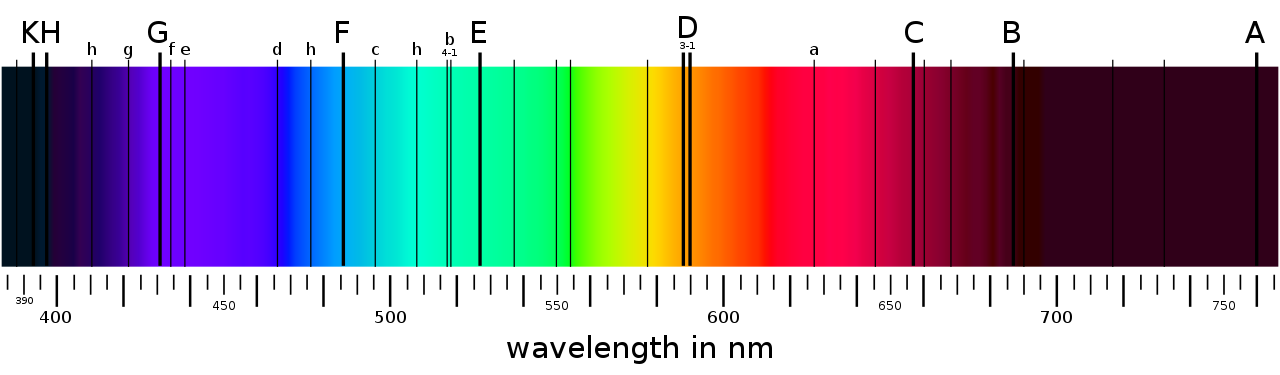}
\end{center}
\caption{Electromagnetic radiation spectrum in the visible wavelength range.}
\end{figure}

\section{Bunsen and Kirchhoff}

  Experiments and measurements done with prisms  in the first half of the 19th century suffered from the fact that scientists  could still not simultaneously  observe and measure   the wavelengths of the dark lines or emission lines  accurately. With the development of
 diffraction-grating spectroscopy, to which Fraunhofer also
contributed,  precise quantitative measurements and comparisons could be made. German physicists and chemists Gustav Kirchhoff (1824-1887) and Robert  Bunsen (1811-1899) developed a prism spectroscope that improved on the one used by Fraunhofer. 
 They were able to show that the dark D-lines in the solar spectrum at about 589 nanometers agree with the lines produced by sodium salts in the flame. They developed methods of spectral analysis with a spectrometer. An interesting  first application was the discovery of new elements    by them. In fact by 1861, while investigating the spectra of alkali metals, Bunsen and Kirchhoff  discovered two new alkali metals,   {\it cesium}  and {\it rubidium}.  
 
 \medskip 
 
 But  an even more dramatic application of spectroscopy was the discovery of the element {\it helium}. Helium   is the second most abundant element in the universe after hydrogen, yet it was first discovered on the Sun before it was found on Earth! How did this happen? On August 18, 1868, the French astronomer Pierre-Jules-C\'{e}sar Janssen detected a bright new yellow line, with a wavelength then reported as 587.49 nanometers, in the spectrum of the Sun during his observation of a total eclipse in  Guntur, India. That line did not match with any lines from known elements on Earth. It was thus postulated that it must be from an unknown element. 
  This unknown element was named helium by English astronomer Norman Lockyer, who had detected the line independently two months later, and whose report reached the French Academy the same day as Janssen's.  The Italian physicist Luigi Palmieri reported the helium line in a sublimate from Vesuvius in 1881, but his observation was never confirmed. The formal discovery of helium on Earth  was made in 1895 by William Ramsay and, independently, by two Swedish chemists, Per Teodor Cleve and Nils Abraham Langlet, who found helium emanating from the uranium ore cleveite.

 \medskip

 The work of  Kirchhoff and Bunsen provided tremendous stimulus to spectroscopic research. By  comparing the Sun's spectrum with flame or spark spectra of salts and metals, they made the first chemical analysis of the Sun's atmosphere. 
Their work established   spectroscopy as a new tool in chemical analysis. 
Kirchhoff's  three laws of spectroscopy  succinctly  summarized some of the most important facts of spectroscopy:
\begin{enumerate}
\item A solid, liquid, or dense gas excited to emit light will radiate at all wavelengths and thus produce a continuous spectrum.
\item A low-density gas excited to emit light will do so at specific wavelengths and this produces an emission spectrum.
\item If light composing a continuous spectrum passes through a cool, low-density gas, the result will be an absorption spectrum.
\end{enumerate}

The wavelengths of the emission or absorption lines depend on the constituent atoms or  molecules.  
Each atom or molecule exhibits a unique   pattern of lines.

\begin{figure}[H]
\begin{center}
\includegraphics[scale=0.5]{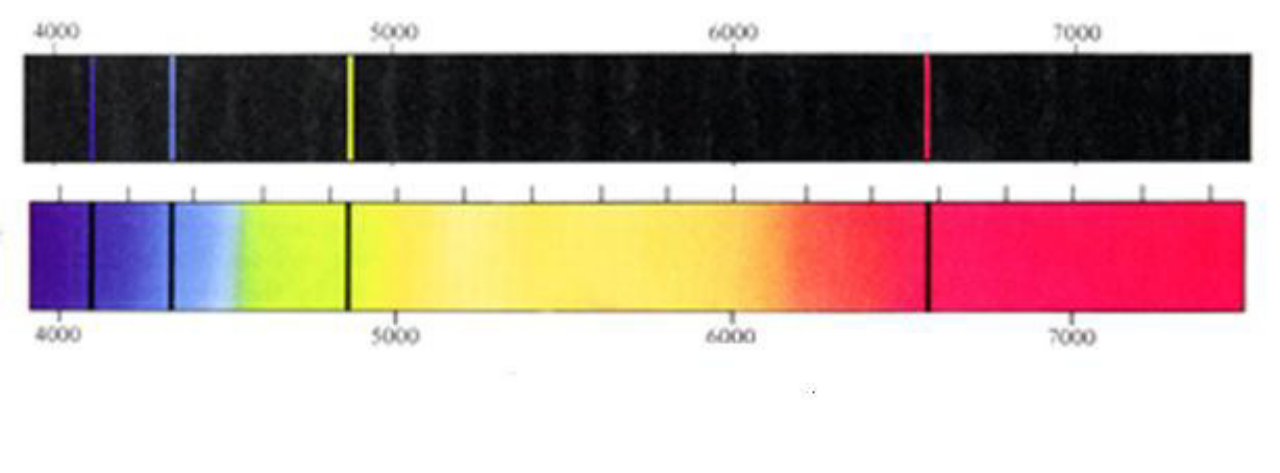}
\end{center}
\caption{Emission and absorption lines of hydrogen in the visible range.}
\end{figure}

\begin{figure}[H]
\begin{center}
\includegraphics[scale=0.4]{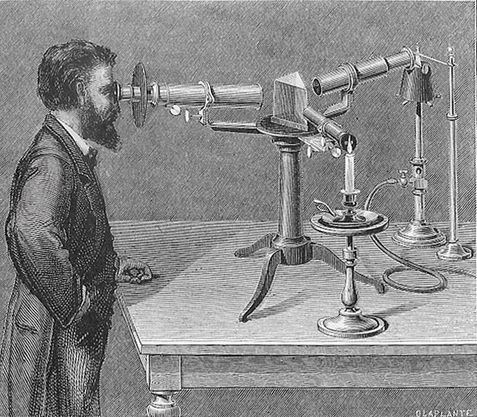}
\end{center}
\caption{Kirchhoff's spectroscope}
\end{figure}

\vskip 1cm

\begin{figure}[H]
\begin{center}
\includegraphics[scale=0.6]{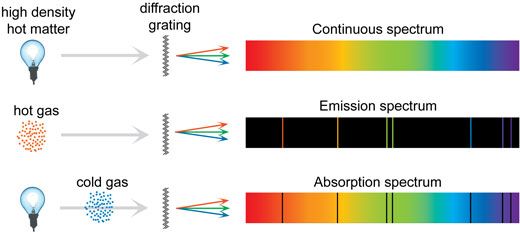}
\end{center}
\caption{Continuous, emission, and absorption spectra}
\end{figure}

A deeper understanding of emission, absorption, and continuous spectra and the  mechanism behind them  had to wait for the creation of quantum mechanics. This we shall follow up in the next chapter. For now, however, let us turn to the study of the numerical patterns in the emission and absorption spectra of elements, which we shall do in the next section.

\section{Balmer's formula and the Ritz-Rydberg combination principle}
\label{BFRR}

\begin{quotation}

\noindent {\it ``After the discovery of spectral-analysis no one trained in physics could doubt that the problem of the atom would be solved when physicists had learned to understand the language of spectra. So manifold was the enormous amount of material that had been accumulated in sixty years of spectroscopic research that it seemed at first beyond the possibility of disentanglement. An almost greater enlightenment has resulted from the seven years of Röntgen spectroscopy, inasmuch as it has attacked the problem of the atom at its very root, and illuminates the interior. What we are nowadays hearing of the language of spectra is a true `music of the spheres' within the atom, chords of integral relationships, an order and harmony that becomes ever more perfect in spite of the manifold variety. The theory of spectral lines will bear the name of Bohr for all time. But yet another name will be permanently associated with it, that of Planck. All integral laws of spectral lines and of atomic theory spring originally from the quantum theory. It is the mysterious organon on which Nature plays her music of the spectra, and according to the rhythm of which she regulates the structure of the atoms and nuclei.''}\\ 
― Arnold Sommerfeld\footnote{ Atombau und Spektrallinien (Atomic structure and spectral lines), printed first in 
1919.}

\end{quotation}

The monumental eight-volume  {\it Handbuch der Spectroscopie} (1900-1934) by German   physicist  and  spectroscopist  Heinrich Gustav Johannes Kayser (1853-1940) is a testament  to the amazing amount of experimental data of spectra of elements, molecules, and light from stars,  compiled from the second half of the 19th century up to 1930.  Yet, as always in science, the data has to be understood, organized, and eventually tied to, or even derived from,  an overarching theory. A first breakthrough in this direction was the discovery of a simple formula by  Balmer that accurately gave  the  hydrogen emission spectrum in the visible range. 
After much work by many researchers motivated by this formula,  a partial understanding of emission and absorption spectral lines  eventually came  in   the form of the Ritz-Rydberg combination principle, which is  the purely empirical   realization that the frequencies  of spectral lines can be organized as differences  of certain numbers called {\it spectral terms}. 
We shall sketch a brief account of these  empirical discoveries  in this section.

\medskip A dynamical theory of line spectra had,  however,  to wait for the development of quantum mechanics in 1925-1926 by Heisenberg and Schr\"odinger.  An intermediate semiclassical theory, now known as old quantum theory,  was put forward  by  Niels Bohr in 1913.  Bohr's theory  turned out  to be incomplete and inadequate and was   replaced by  the  quantum mechanics of Heisenberg and Schr\"odinger.  We are now really getting ahead of ourselves as we start discussing quantum theory only in the next chapter. So  let us start with Balmer's work for now.

\vskip 1cm

\begin{figure}[H]
\begin{center}
\includegraphics[height=260bp]{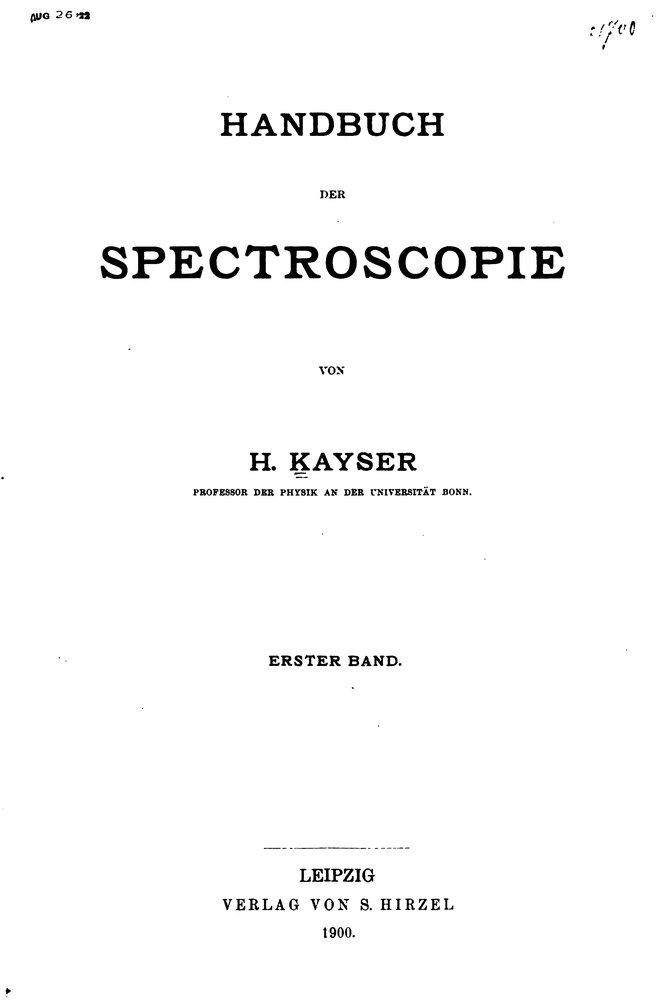}
\end{center}
\caption{Handbook of spectroscopy, 1900-1934,  in eight  volumes by Heinrich Kayser}
\end{figure}

After the development of diffraction spectrometers,   precise  measurement of the wavelengths of line spectra became possible.  By 1871, Anders  {\AA}ngstr\"om (1814-1874),  a  Swedish physicist and one of the founders of the science of spectroscopy,  had made precise  measurements of the wavelengths of  the four visible lines of the hydrogen spectrum. He found that   the visible emission spectrum of  hydrogen  comes in four wavelengths, 410 nm, 434 nm, 486 nm, and 656 nm\footnote{nm  = nanometer = $10^{-9}$ meters}. These emission lines are labeled  as $H_{\delta}, H_{\gamma}, H_{\beta}, H_{\alpha}$, respectively. Now we know  that they  correspond to emissions of photons by electrons in excited states transitioning to the quantum level described by the principal quantum number $n=2$.

\medskip

\begin{figure}[H]
\begin{center}
\includegraphics[scale=0.3]{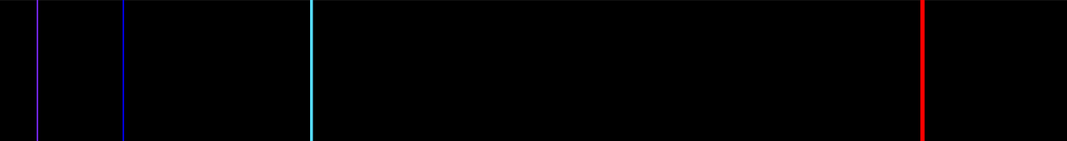}\\
\end{center}
\caption{The four visible hydrogen emission spectrum lines in the Balmer series. $H_{\alpha}$  is the red line at the right. }
\end{figure}

 {\AA}ngstr\"om  had also compiled an atlas of the solar spectrum with the wavelengths of over a thousand lines. He introduced the unit  of length of $10^{-10}$ meters, now called {\aa}ngstr\"om, which is  still in use, to express the  wavelengths.

   \medskip
    
      With  precise data on wavelengths at hand, the search for numerical regularities in the spectra of elements   began  in earnest.  A first thought was that, by analogy with  music and sound, the  wavenumbers of line spectra would be multiples of a fundamental unit and in arithmetic progression. This idea was abandoned after a careful statistical analysis by Arthur Schuster in 1881 showed that the analogy was  erroneous. In fact now we know the reason. The reason for the existence of harmonic overtones in string instruments is the periodicity of the problem and Fourier analysis. Nothing like that exists in the Hamiltonian of the hydrogen atom. Incidentally, the frequencies of a drum, a circular one say, are not multiples of a fundamental frequency.

\medskip

The first hint at  the correct  mathematical structure hidden in the spectral lines  was arrived at  by the Swiss schoolteacher and numerologist Johann Jacob Balmer (1825-1898).  In 1885 Balmer, then 60 years old,  published his first paper in physics. In this  short note  he proposed a  purely empirical formula for the four visible hydrogen lines 
$H_{\alpha},  H_{\beta}, H_{\gamma}, H_{\delta}$ in the form 

$$H_{\alpha}={\frac{9}{5}}L, \, \ H_{\beta}={\frac{16}{12}}L,\,
\ H_{\gamma}={\frac{25}{21}}L, \, \ H_{\delta}={\frac{36}{32}}L,$$
  where the value of the length $L$, denoted $h$ in Balmer's paper,  is approximately
$3645.6\times 10^{-8}$~cm. In other words, the wavelengths of
the lines in the above figure  are of the  form
$$\lambda ={\frac{n^2}{n^2-4}}\,L\,,\hbox{~where }\,n\,\hbox{~is an
integer equal to 3, 4, 5 or 6.}$$

\begin{quotation}

\noindent {\it ``The wavelengths of the first four hydrogen lines are obtained by multiplying the fundamental number h = 3645.6 in succession by the coefficients 9/5; 4/3; 25/21; and 9/8. At first it appears that these four coefficients do not form a regular series; but if we multiply the numerators [and denominators]\footnote{The bracketed words are ours: the English translation omits them, whereas Balmer's German says that the second and fourth coefficients are ``durch vier erweitert,'' expanded by four.} in the second and the fourth terms by 4 a consistent regularity is evident and the coefficients have for numerators the numbers $3^2$, $4^2$, $5^2$, $6^2$ and for denominators a number that is less by 4.''} (Johann  Balmer, 1885)\endnote{Balmer, J. J. (1885). ``Notiz \"uber die Spectrallinien des Wasserstoffs'' (Note on the spectral lines of hydrogen). Annalen der Physik und Chemie. 3rd series (in German). 25: 80-87.}
\end{quotation}

These four lines are part of the Balmer series, obtained as a result of emission of photons by hydrogen atom  electrons
while transitioning from a high-energy state with principal quantum number $n > 2$    to a lower-energy state  with quantum number $n = 2$. 
  Over time, experimentalists discovered many other lines in the emission spectrum of hydrogen in the infrared and ultraviolet regions. All these lines, as well as lines for other atoms,  could also be organized  into series, and an immediate question was to discover their regularities.  It took some 20 years of work by many investigators  to reach  a general understanding of the structure of line spectra. The main contributions were  due to Rydberg as we recall now.

\medskip

In 1888 the Swedish physicist Johannes  Rydberg (1854-1919)  found a formula for the series of lines of the alkali metals, of which Balmer's formula is a special case. It later turned out that his formula gives the wavelengths  $\lambda$ of all hydrogen emission or absorption lines, those of the series of Lyman (observed from 1906 on) and of Paschen (1908) included, in the form

\begin{equation}{\displaystyle {\frac {1}{\lambda  }}=R_H\left({\frac {1}{n_{1}^{2}}}-{\frac {1}{n_{2}^{2}}}\right),} \label{BalmerFormula}
\end{equation}
where $ R_H$ is the Rydberg constant for hydrogen. Balmer's formula corresponds to $n_1=2$ and $n_2=3, 4, 5, 6$. 
 For the alkali metals, Rydberg noticed that the emission frequencies   of the so-called  sharp series in line spectra  can be (approximately) written  as 
 $$\nu_n^s = \frac{R}{(1+P)^2}- \frac{R}{(n+S)^2}$$
 where $R$ is the universal Rydberg constant, the $\nu_n^s$ are wavenumbers, as in Rydberg's work, $n$ is an integer, and $P$ and $S$ are constants,  with similar formulas for other series.

\begin{figure}[H]
\begin{center}
\includegraphics[scale=0.7]{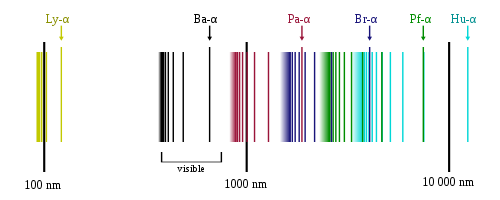}
\end{center}
\caption{The hydrogen spectral series Lyman, Balmer, Paschen, Brackett, Pfund, and Humphreys, on a logarithmic scale.}
\end{figure}

The   Ritz-Rydberg combination principle is an empirical law  proposed by the Swiss theoretical physicist Walther Ritz (1878-1909)  
in 1908 to describe the regularities  of the spectral lines for all atoms. Ritz's crucial contribution was the realization that the spectrum of an atom is not just a collection of unrelated frequencies, but that these frequencies are structured as differences between more fundamental entities. Spectral lines arise from transitions between quantized energy levels; the frequencies are proportional to energy differences, and Ritz anticipated this structure well before quantum mechanics provided its full theoretical explanation.

%The principle states that the spectral lines of any element include frequencies that the  difference of the frequencies %of two other lines. An alternative version  states that the wavenumber  of each spectral line can be written as the %difference of two terms. In the simplest case of the Hydrogen atom this term  is of form $T_n = \frac{R_H}{n^2}$. 

\medskip 

Let's outline the new insights into line spectra that were established empirically by 1910. Initially, it was evident that the frequencies emitted by an atom did not conform to a simple group structure akin to that of a string instrument. Contrary to expectations, the addition of two frequencies from the spectrum did not always yield another frequency. Instead, experimental observations led to the formulation of the Ritz-Rydberg combination principle, which allowed for the indexing of spectral lines using pairs of elements from a set of indices, denoted as $\Delta$. The elements of $\Delta$, known as spectral terms, represent the fundamental building blocks of the spectrum.
The frequencies $\nu_{ij}$ and $\nu_{k\ell}$ could only combine when the second index of one frequency matched the first index of the other, resulting in a new frequency $\nu_{i\ell} =\nu_{ij} +\nu_{j\ell}$. However, it wasn't until the development of a quantum theory of atoms and radiation that this combination principle found firm theoretical footing.

\medskip

After Ritz, attention shifted from spectral analysis to term analysis, aiming to understand the origins and significance of spectral terms like $T_n = \frac{cR_H}{n^2}$. In essence, researchers sought to understand  how these terms emerged and what they signified within the broader context of atomic spectra.

\begin{figure}[H]
\begin{center}
\includegraphics[scale=0.7]{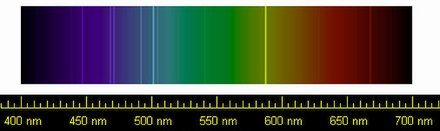}
\end{center}
\caption{Bohr's atomic theory failed to adequately explain the spectra  of  helium and multi-electron  atoms in general. }
\end{figure}

Niels Bohr tried to  answer  this question by quantizing, i.e.,  discretizing,  the angular momentum of the  electron in his paper of 1913. 
His quantum theory of the hydrogen atom implied  that bound states of hydrogen atoms could only occupy discrete energy levels. The absorption or emission of a photon corresponded to a transition between two of these energy levels, with the energy of the photon being equal to the difference between the energies of the two levels.
This worked fine for the hydrogen atom,   but it
was unable to predict the intensities and polarizations of the spectral lines. It also faced great difficulty in dealing with multi-electron atoms or selection rules.
  We shall  see later in this book  how quantum mechanics succeeded in solving the riddle of line spectra. But for now let us explain yet another major puzzle that defied any solution in the 19th century,  and that was  to understand   the blackbody radiation.

\begin{figure}[H]
\begin{center}
\includegraphics[scale=0.6]{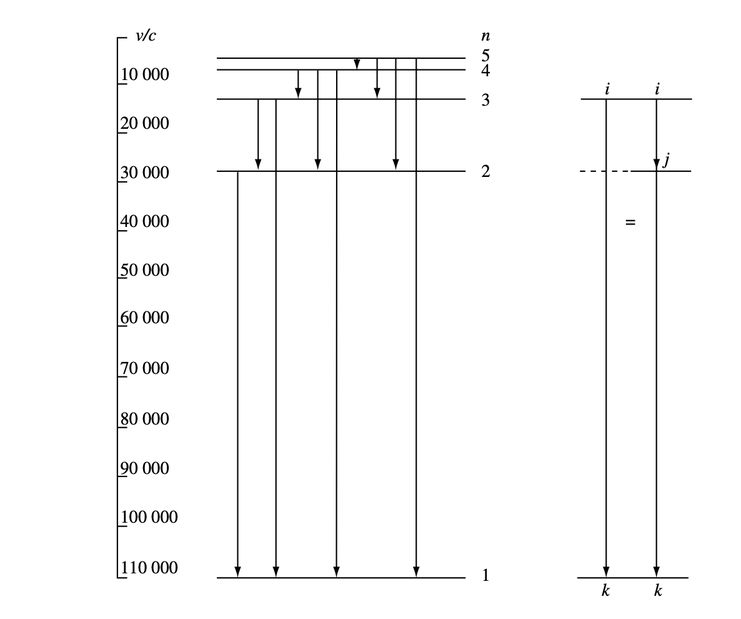}
\end{center}
\caption{Transitions in the hydrogen atom. They are indexed by a pair of indices $(i, j)$.}
\end{figure}

\section{The mysterious blackbody radiation}

The blackbody radiation problem arose in the late 19th century from attempts to characterize the spectrum of electromagnetic radiation emitted by an idealized ``blackbody''---an object that absorbs and re-emits radiation at every frequency without any reflection or transmission losses. Experimental measurements showed that the intensity of emitted radiation rises with frequency, peaks, and then diminishes at higher frequencies. Classical physics led to the Rayleigh--Jeans law\footnote{$\nu$ is  frequency, $T$ is absolute temperature, $k_B$ is the Boltzmann constant and $c$ is the speed of light.}
\[
\rho(\nu) = \frac{8\pi \nu^2 k_B T}{c^3},
\]
where $\rho(\nu)$ is the energy density of the radiation per unit frequency.
While this expression matches observations for low frequencies, it implies that the total energy would diverge at high frequencies. This nonsensical outcome was termed the ``ultraviolet catastrophe.'' Essentially, classical equipartition arguments (where each frequency mode is assigned an energy proportional to \(k_B T\))  led to infinite radiated power in the high-frequency regime, contradicting both experiment and common sense.

\medskip 

Max Planck's revolutionary solution introduced the concept that electromagnetic energy could be exchanged only in discrete packets (or ``quanta'') of energy \(E = h \nu\), where \(h\) is now called Planck's constant. Using this hypothesis, Planck derived the correct radiation distribution formula,
\[
\rho(\nu) = \frac{8\pi h \nu^3}{c^3} \,\frac{1}{\exp\left(\frac{h \nu}{k_B T}\right) - 1},
\]
which falls to zero at high frequencies, so that the total energy is finite, and aligns with observed data. Physically, the quantization imposes an effective cutoff: the mean energy of a high-frequency mode falls off exponentially, because the energy increments become too large to be populated at a given temperature. Although initially proposed as a mathematical device to fit the data, Planck's assumption paved the way for modern quantum theory, reshaping our understanding of radiation and matter at the microscopic scale. In the next chapter we 
shall return  to this question in  more detail.

\section{For whom the bell tolls}
\label{BellTolls}
In anticipation of a central theme explored in our book, namely the connection between spectra and shape, we feel compelled to share an insightful excerpt from an essay by Sir Arthur Schuster, a German-British physicist, dating back to 1882. It's remarkable to note that this piece predates the discovery of Balmer's formula by three years, a formula that would reveal the precise mathematical pattern underlying the spectrum of the hydrogen atom.

\medskip

\noindent {\it ``It is the ambitious object of spectroscopy to study the vibrations of atoms and molecules in order to obtain what information we can on the nature of the forces which bind them together. \dots\ But we must not too soon expect the discovery of any grand and very general law, for the constitution of what we call a molecule is no doubt a very complicated one,  and the difficulty of the problem is so great that were it not for the primary importance  of the result which we may finally hope to obtain, all but the most sanguine might well be discouraged to engage in an inquiry which, even after many years of work, may turn out to have been fruitless. We know a great deal more about the forces which produce the vibrations of sound than about those which produce the vibrations of light. To find out the different tunes sent out by a vibrating system is a problem which may or may not be solvable in certain special cases, but it would baffle the most skilful mathematician to solve the inverse problem and to find out the shape of a bell by means of the sounds which it is capable of sending out. And this is the problem which ultimately spectroscopy hopes to solve in the case of light. In the meantime  we must welcome with delight even the smallest step in the desired direction.''}\\
― Arthur Schuster\footnote{Arthur Schuster, {\it The Genesis of Spectra.} Report of the Fifty-Second Meeting of the British Association for the Advancement of Science (Held at Southampton in August 1882).}

\medskip

\begin{figure}[H]
\begin{center}
\includegraphics[height=235bp]{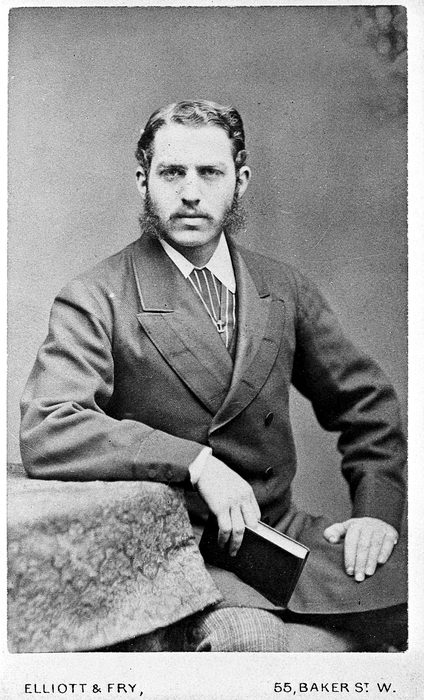}
\end{center}
\caption{Sir Arthur Schuster (1851-1934) as a young man. Photo: Elliott \& Fry, Wellcome Collection, CC BY 4.0.}
\end{figure}

Schuster's visionary essay on spectroscopy and its associated challenges can be considered a preliminary outline for a comprehensive program in physics and mathematics. Within the realm of physics, Schuster, along with many others of his time, recognized that understanding  the mysteries of spectra necessitated a thorough comprehension of matter's structure and the dynamical  processes occurring within it. However, from a mathematical standpoint, Schuster was remarkably ahead of his time. He eloquently articulated a problem that would later become known as the {\it inverse spectral problem}  within the field of {\it spectral geometry}---the task of determining the shape of an object, such as a bell, based on its modes of vibration.

\medskip 

\begin{figure}[H]
\begin{center}
\includegraphics[scale=0.4]{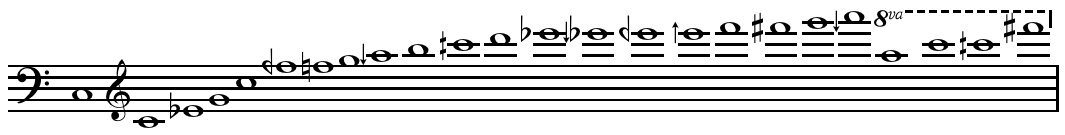}
\end{center}
\caption{Spectrum of the tenor bell of Winchester Cathedral as analyzed by Jonathan Harvey using the fast Fourier transform.}
\end{figure}

\medskip 
Schuster's ambitious program  in both physics and mathematics took several decades to realize. 
 In the domain of physics, it was not until 1925-1926 that the full development of quantum mechanics provided the necessary framework to address the complexities involved in understanding spectra. On the mathematical front, significant progress was made by Hermann Weyl in 1911 with his groundbreaking {\it asymptotic law}. This law established a connection between the volumes of domains in Euclidean space and the spectrum of the Laplace operator, marking the birth of spectral geometry.
Weyl was answering a question Lorentz had raised in 1910 about blackbody radiation: whether the number of modes of radiation in a cavity below a given frequency depends only on its volume, as the Rayleigh-Jeans and Planck formulas assume; we return to this in Section~\ref{WeylAsymptotic}.

\begin{figure}[H]
\begin{center}
\includegraphics[scale=0.6]{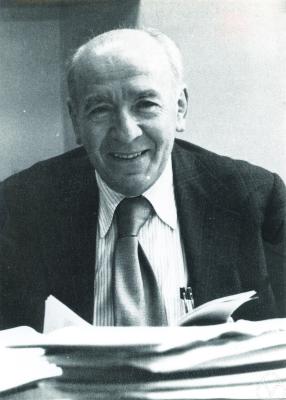}
\end{center}
\caption{Mark Kac (1914-1984). Photo: Konrad Jacobs, Oberwolfach Photo Collection, CC BY-SA 2.0 de.}
\end{figure}

As we shall see   in Section~\ref{musicshape},  years later in  1966  the question of Arthur Schuster was reformulated 
by the Polish-American mathematician   Mark Kac  in his acclaimed  article {\it ``Can One Hear the Shape of a Drum?''}. In paraphrasing this  question, Kac spoke of a drum, the image in which, as he relates, Lipman Bers had put the problem, in stark contrast to the Victorian-era bells favored by Schuster, but the questions were basically the same.  The stage was now set for  a deeper understanding of the  subject.   In fact John Milnor had already observed   in 1964 in a one-page article  that a theorem due to the German mathematician Ernst  Witt implied the existence of a pair of 16-dimensional flat tori that have the same spectrum but different shapes. However, the problem in two dimensions remained open until 1992, when Carolyn Gordon, David Webb and Scott Wolpert  constructed a pair of regions in the Euclidean plane that have different shapes but identical spectra. We shall return to these remarkable developments in  Chapter~\ref{GeomSpec} on spectral geometry.

 \newpage
\theendnotes
\setcounter{endnote}{0}

\chapter{Quanta}

\label{Quanta}

As we discussed earlier, Riemann concluded his Habilitationsvortrag with a visionary reflection on the nature of space, observing:  {\it ``The answer to these questions can only be got by starting from the conception of phenomena which has hitherto been justified by experience, and which Newton assumed as a foundation, and by making in this conception the successive changes required by facts which it cannot explain."} This statement captures the spirit of scientific evolution: the gradual refinement of our conceptual frameworks in light of empirical inadequacies. In this chapter and the next, we take up Riemann’s challenge in a modern context by examining the radical shift brought about by quantum mechanics, a shift that compels us to reimagine the very fabric of geometric space. Unlike classical Newtonian mechanics, which presupposes a fixed and absolute spatial backdrop, quantum theory introduces a fundamentally non-classical logic, where observables do not necessarily commute and spatial notions are encoded algebraically. This conceptual rupture does not merely revise our picture of physical processes; it invites a reformulation of geometry itself into one that may ultimately transcend the classical continuum in favor of a quantum or  noncommutative geometry.

\section{Paradise lost and  paradise regained} 

\begin{quote}
{\it   ``Ring the bells that still can ring\\
Forget your perfect offering\\
There is a crack, a crack in everything\\
That's how the light gets in."}\\
---Leonard Cohen
\end{quote}

In this section, we briefly examine the contrasting states of mathematics and theoretical physics around the turn of the twentieth century. Prior to the emergence of a foundational crisis in physics, 
the three great theoretical frameworks of the nineteenth century (Newton’s classical mechanics, Maxwell’s electrodynamics, and the statistical mechanics of Boltzmann and Gibbs)  seemed sufficient to describe the workings of nature.
It was often thought that what remained was merely a matter of refining measurements and applying minor corrections to established theories.

\medskip

Yet, gradually, clouds began to gather on the horizon, and a mood of uncertainty replaced the prevailing confidence.
As sophisticated and successful as these classical theories were, they increasingly proved inadequate when confronted with new experimental findings emerging from all directions.
The Michelson-Morley experiment revealed that Maxwell’s electrodynamics conflicted sharply with the Galilean principle of relativity, a cornerstone of Newtonian mechanics.
Simultaneously, troubling discrepancies between the equipartition theorem of statistical mechanics and experiment pointed to deeper theoretical flaws.
Beyond these theoretical tensions, a revolution was brewing in the laboratory: the discovery of the electron,  of X-rays and of the phenomenon of radioactivity opened entirely new windows onto the physical world.\footnote{For a great account of this revolution we recommend reading the book by Abraham Pais,
{\it Inward Bound: Of Matter and Forces in the Physical World.}}

\medskip 

Solutions to these challenges came in the form of major new theoretical frameworks: the special theory of relativity, quantum mechanics, the general theory of relativity, quantum field theory, and the standard model of particles and forces.
In merging the first two of these,  relativity and quantum mechanics,  Paul Dirac took a decisive early step with the introduction of the Dirac equation: a relativistically invariant equation governing the behavior of the electron and its interaction with radiation.

\medskip

Remarkably,  the  Dirac equation, in  its Euclidean version,  is the central idea  that  allows us to pass from classical geometry to noncommutative geometry. To understand this crucial point will take us on  a  tour of geometry and topology in Chapters~\ref{Ode} and~\ref{GeomSpec}, especially the work of Hermann Weyl on the distribution of eigenvalues of elliptic operators (Section~\ref{WeylAsymptotic}) on the one hand, and  the work of mathematicians Michael Atiyah and Isadore  Singer in the 1960s and their celebrated  Index Theorem,  on the other.  
In these chapters we shall  see that the discovery of quantum effects  had a profound impact, not only on physics, but also on pure mathematics. Sometimes  new mathematical structures, like algebras of operators,   had to be created to account for new phenomena and to provide  an adequate language.   Our goal in the present chapter is to give a short account of  the early history of quantum mechanics as a preparation for the new idea of noncommutative space.

 \medskip 

Fast-forwarding to the present time, we are confronted by a conspicuous gap in our understanding of the physical world: the absence of a comprehensive quantum theory of gravity.
Despite numerous efforts, a consistent framework that fully reconciles Einstein’s general theory of relativity with the principles of quantum mechanics remains elusive.
Yet it is increasingly clear that our grasp of the geometry of space and time,  and perhaps of geometry itself, is intimately related to unraveling the mysteries of quantum gravity.

\medskip 
  
    In stark contrast to the growing sense of unease in physics, mathematics at the dawn of the twentieth century was experiencing a period of conceptual consolidation. After a long and arduous search  through foundational questions  that went on for  at least two millennia,  mathematicians had finally discovered their “paradise” in Cantor’s 
set theory, a unifying framework that offered clarity, rigor, and a powerful language  for the development of modern mathematics. 
    Hilbert's famous saying  
  \begin{quotation}
    \noindent {\it ``Aus dem Paradies, das Cantor uns geschaffen, soll uns niemand vertreiben k\"{o}nnen.''}\footnote{ ``From the paradise that Cantor created for us no-one shall be able to expel us,"     
 David Hilbert,  \"{U}ber das Unendliche (On the Infinite), Math. Ann. 95, 1926, page 170.}
\end{quotation}
 captures the essence of the situation eloquently.  For mathematics, the nineteenth century had in fact been a time of reckoning, 
 a time  to deal with its rather shaky foundations. Numerous questions,   from  the nature  of the  infinitesimals of Newton and Leibniz,  to the  lack of a good definition of real numbers and many other concepts of analysis, geometry and algebra,  were waiting to be answered. As a result many important and useful theorems,  the validity of which nobody would doubt, could not be proved rigorously. It was rightly felt that founding analysis or algebra on geometric or physical ideas is not rigorous enough. The project of {\it arithmetization 
of analysis} by  Cauchy, Weierstrass and  others went a long way toward building analysis on solid foundations. A foundation  independent of geometry, or physics,  for that matter. 
Finally set theory  provided a universal, powerful  language for mathematics in which mathematical concepts could be precisely defined. It also provided means to grapple with infinity and infinite processes at the foundations of analysis and  geometry.  For example, Dedekind's  definition of real numbers, using cuts in the set of rational numbers and published   in 1872,\endnote{The original German title of Richard Dedekind's famous work \textit{Continuity and Irrational Numbers} is \textit{Stetigkeit und irrationale Zahlen}.
This short but enormously influential work introduced what are now called Dedekind cuts as a rigorous construction of the real numbers. Dedekind found this definition on November 24, 1858, but published the essay only in 1872.}   ended a kind of embarrassing situation in mathematics where  a concept as important as that of real numbers,
 at the foundation of  mathematical   analysis, differential geometry and topology,  had not yet been properly defined and understood.

\medskip

Thus, set theory rapidly became the `lingua franca' of mathematicians:  the   language in which  they  sought to formalize the concepts of infinity, continuity, and number.
However, this ambitious edifice was soon shaken by the discovery of internal contradictions.
In 1901, Bertrand Russell uncovered what became known as Russell’s paradox, revealing a fundamental inconsistency in naive set theory,  the very system that had been envisioned to provide mathematics with an unshakable foundation. 
In response, Ernst Zermelo proposed the first axiomatic version of set theory in 1908, aiming to eliminate such paradoxes by carefully specifying the permissible operations on sets. 
Yet even in this more rigorous framework, difficulties remained. 

 \medskip
The Axiom of Choice (AC), introduced by Zermelo to prove that every set could be well-ordered, sparked considerable debate due to philosophical concerns about the existence of mathematical objects that cannot be explicitly constructed. This controversy, however, spurred significant advancements in mathematics.
In 1970, Robert Solovay demonstrated a profound result: it is consistent with set theory (assuming the existence of an inaccessible cardinal) that every subset of the real line is Lebesgue measurable, provided the full AC is not assumed. In his model, known as the Solovay model, mathematics operates within the Zermelo-Fraenkel axioms augmented by the principle of dependent choice, a weaker and more constructive alternative to AC. By sidestepping the full AC, Solovay showed that classically problematic phenomena associated with non-measurable sets, such as the Banach-Tarski paradox, could be eliminated, thereby bringing a greater sense of order to real analysis.\endnote{The Banach-Tarski paradox states:
A solid ball in 3-dimensional space can be split into a finite number of pieces (specifically, five), and these pieces can then be reassembled using only rotations and translations  into two balls that are each the same size as the original.} This achievement highlighted both the subtle influence of AC and the versatility of modern set-theoretic methods in constructing diverse mathematical frameworks.

\medskip 

Furthermore, within Solovay's universe, a striking characteristic emerges concerning noncommutative spaces, such as the space of leaves of a foliation or the space of orbits of an ergodic action: these spaces cannot be injected into the real line. This property underscores the limitations of classical frameworks based on real-valued functions and emphasizes the necessity for a new approach. Consequently, replacing the commutative algebra of real-valued functions with a noncommutative algebra that accurately reflects the  underlying quotient relation becomes crucial. This fundamental shift forms a cornerstone of noncommutative geometry.

\medskip 

Growing awareness of the subtle consequences of the Axiom of Choice, especially through results such as Solovay’s, encouraged greater flexibility in foundational approaches. 
Rather than adhering rigidly to a single canonical framework, mathematics progressed by exploring and formalizing increasingly sophisticated structures, often  adapting the underlying axiomatic systems to suit the nature of the problems at hand.

\medskip

Kurt Gödel's {\it Incompleteness Theorem} of 1931 showed not only that no consistent formal system capable of expressing elementary arithmetic can prove its own consistency, but also that there exist true mathematical statements that are inherently unprovable within such a system. This result, however, did not fundamentally undermine confidence in set-theoretic foundations. Later developments, particularly Gregory Chaitin's work in algorithmic information theory, offered a new quantitative perspective on incompleteness by relating the limits of formal reasoning to algorithmic complexity. Chaitin showed that any fixed finite axiomatic system has an inherent limit on the algorithmic complexity of the truths it can prove, implying that sufficiently complex mathematical truths inevitably lie beyond its deductive power. Nevertheless, mathematics continued to flourish by embracing a pragmatic flexibility, adapting foundational frameworks whenever necessary to accommodate new structures and ideas.

\medskip 

 %Kurt Gödel’s  {\it Incompleteness Theorem} of 1931   showed   not  only that no consistent formal system capable of %expressing elementary arithmetic can prove its own consistency, but also that there exist true mathematical %statements that are inherently unprovable within the system.  This result, however, did not fundamentally undermine %confidence in set-theoretic foundations. 
%Later developments, such as Gregory Chaitin’s work in algorithmic information theory, sharpened this perspective:
%Chaitin demonstrated that as the complexity of mathematical statements increases, the proportion of true %statements that are provable tends toward zero.
%Nevertheless, mathematics continued to flourish by embracing a pragmatic flexibility, adapting foundational %frameworks as needed to accommodate new structures and ideas.

This  continued search for new foundations is illustrated by {\it Homotopy Type Theory} (HoTT), developed  by Vladimir Voevodsky and others during the  late 2000s. Rather than taking sets as the primitive objects of mathematics, HoTT is based on Martin-Löf's constructive type theory together with ideas from algebraic topology, interpreting types as spaces and equalities as paths between points. The resulting framework incorporates homotopical and higher-dimensional structures directly into the foundations of mathematics.
Voevodsky's {\it Univalence Axiom} expresses the principle that equivalent mathematical structures should be regarded as identical, thereby formalizing a common mathematical practice that is awkward to express in classical set theory. Whether or not HoTT comes to replace Zermelo-Fraenkel set theory, it provides an alternative and highly flexible foundation, particularly well suited to modern areas such as homotopy theory, higher category theory, and computer-assisted formal verification. Its emergence illustrates that the response to the foundational limitations revealed by Gödel and later sharpened by Chaitin has not been to seek a final, complete foundation, but rather to develop new foundational frameworks adapted to different mathematical contexts.

\section{The crisis in classical physics}
\begin{quotation}
\noindent {\it ``The beauty and clearness of the dynamical theory,  which asserts heat and light to be modes of motion, is at present obscured by two clouds.''}\\
 ―Lord Kelvin\footnote{ Lecture delivered   at the Royal Institution of Great Britain on April  27, 1900.}
\end{quotation}
The clouds over physics to which  Lord Kelvin alluded in his speech  were:
\begin{enumerate}
 \item  The first ``cloud" concerned the nature of the luminiferous ether, a hypothetical medium through which light waves were thought to propagate. Specifically, Kelvin highlighted the problem of Earth's motion through this supposed ether. Experiments, notably the Michelson-Morley experiment, failed to detect any relative motion between Earth and the ether, contradicting expectations. Kelvin acknowledged the seriousness of this issue, stating, ``I am afraid we must still regard Cloud No.~I. as very dense."
 \item  The second ``cloud" pertained to the Maxwell-Boltzmann equipartition theorem, which stated that energy is equally distributed among all degrees of freedom in a system at thermal equilibrium. Kelvin pointed out discrepancies between this theorem and experimental observations, such as the specific heats of gases and the behavior of diatomic molecules. He devoted a significant portion of his lecture to this topic, expressing skepticism about the theorem's universal applicability.
\end{enumerate}

\begin{figure}[H]
\begin{center}
\includegraphics[scale=0.8]{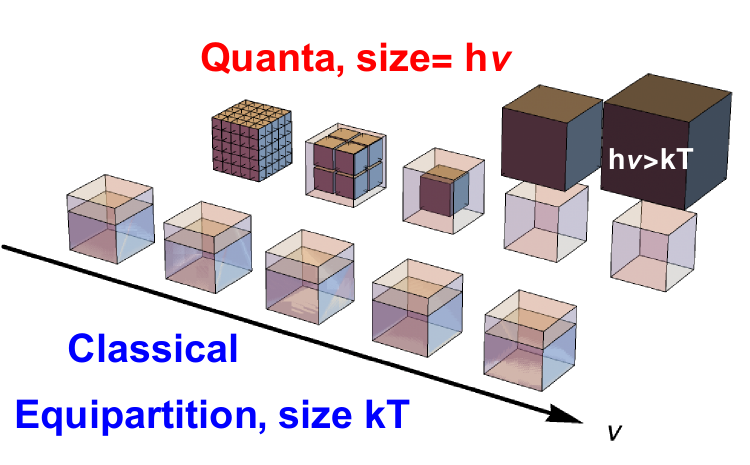}
\end{center}
\caption{Tomonaga's suggestive illustration of the way quanta contradict the equipartition theorem.}
\end{figure}

 Kelvin's lecture did not mention the blackbody radiation problem or the so-called  ``ultraviolet catastrophe," issues that later played  a major role  in the development of quantum mechanics. His concerns were more specifically focused on  the discrepancies between classical equipartition and experimental observations, particularly concerning the specific heats of gases.
This cloud hinted at a deeper failure of classical statistical mechanics. 
Later that same year, Max Planck, confronting the blackbody radiation problem, proposed a radical solution: the quantization of energy exchange between matter and radiation. 
Although Planck’s motivation was distinct, namely seeking to reconcile theory with the observed spectral distribution,  his introduction of energy quanta offered  the first decisive step toward dissipating Kelvin’s second cloud. 
The breakdown of classical equipartition at microscopic scales would, through Planck’s work, become the cornerstone of a new physics: quantum theory.

\section{Planck's radiation law}

\begin{quotation}
\noindent {\it ``Do not all fix'd Bodies, when heated beyond a certain degree, emit Light and shine; and is not this Emission perform’d by the vibrating motions of their parts?''} \\
  ―Isaac Newton,  {\it Opticks}, Query 8, 1704.
\end{quotation}

Indeed, all objects, at a temperature   greater than absolute zero,  emit  electromagnetic radiation at all frequencies.  As was eventually understood, this happens because the thermal energy of the body excites its atoms and molecules to higher energy states, and on falling back to lower energies they emit electromagnetic radiation. 
For example,
it is a common experience that metals, like iron, when heated, start to glow and emit electromagnetic radiation. At low temperatures  their  color is red and as temperature is increased it changes to a yellow-white color, and then to white.  This radiation,  known as {\it thermal radiation},  is the result of the conversion  of thermal kinetic energy into  electromagnetic energy.  Of course only a  small portion of this radiation is visible to the human eye. The peak frequency and the distribution of frequencies and their  intensities  depend on the  temperature and specifics of the body.   This dependence on the specifics of the radiating body is, however, an unwanted complication.

\begin{figure}[H]
\begin{center}
\includegraphics[width=0.9\textwidth]{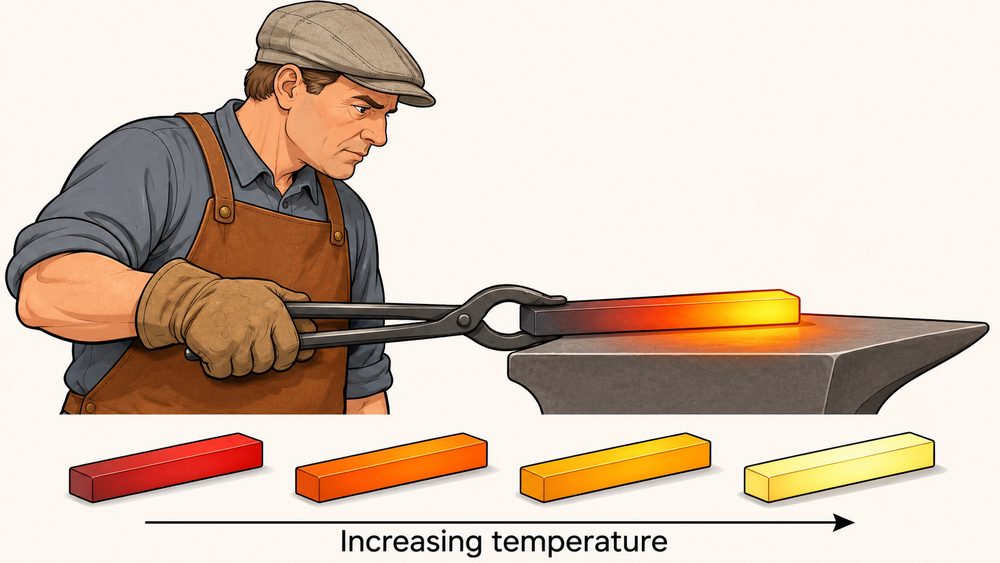}
\end{center}
\caption{Blacksmiths estimate   temperatures by the color of the glow.}
\end{figure}

\medskip

To resolve this issue,
in 1859-1860  Kirchhoff introduced the idea of a {\it blackbody}, an object  
which is a perfect absorber and hence a perfect emitter of light. It plays the role of a reference body.  
A body  with a perfectly black surface is a good blackbody.   Alternatively, as Kirchhoff himself suggested,
an oven with a tiny hole  in one of its walls is a good example of a blackbody.   The radiation coming  out of the hole is as close  to  perfect blackbody radiation  as one can get.
For this reason the blackbody radiation was called, in German,  {\it Hohlraumstrahlung}, the cavity radiation,  by  Kirchhoff. Once a blackbody  is  at thermal equilibrium it emits the absorbed energy in the form of electromagnetic waves at all frequencies.

\begin{figure}[H]
\begin{center}
\includegraphics[scale=0.5]{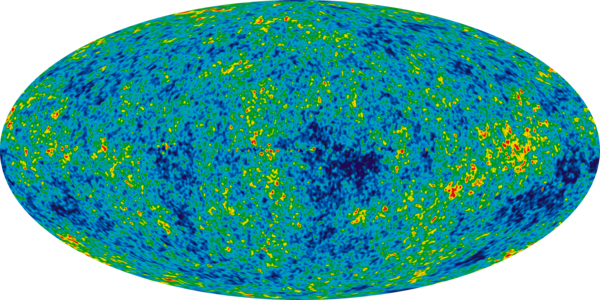}
\end{center}
\caption{The cosmic microwave background radiation (CMB) has an almost perfect blackbody spectrum; this nine-year WMAP image (2012) shows its temperature fluctuations, 13.772±0.059 billion years old, in a range of ±200 microkelvins.}
\end{figure}

Based on theoretical arguments,  Kirchhoff  conjectured in  a paper in 1860\endnote{Kirchhoff,  G. (1860). ``Ueber das Verhältniss zwischen dem Emissionsvermögen und dem Absorptionsvermögen der Körper für Wärme und  Licht". Annalen der Physik und Chemie. 109 (2): 275-301.}  that there should exist  a universal function
$ \rho (\nu, T)$
that gives the spectral emissive power of  a blackbody per unit  area  and per unit solid angle  at absolute temperature $T$ for  frequency  $\nu$. Chapter~\ref{Spectrum} wrote the same laws for the energy density, which is $4\pi/c$ times this radiance. He challenged the theoreticians and experimentalists to find this  function. 

\medskip 

In 1893, Wilhelm Wien was able to simplify  the search for the function of two variables  $ \rho (\nu, T)$ by showing that there exists a function $F$ in one variable such that  the blackbody spectral radiance is proportional to $\nu^3 F(\nu / T)$. He used in his derivation of this  strong version of the ``displacement law"  the adiabatic principle of thermodynamics that a thermal equilibrium state, when expanded very slowly, stays in thermal equilibrium. But the exact form of the function $F$ remained elusive. 
  One of the main problems was that the  classical theories   gave very wrong results  at high frequencies and predicted that a  blackbody, at thermal equilibrium,  would emit an  infinite quantity of energy, which is absurd, of course.   This  problem   came to be known as the {\it ultraviolet catastrophe}, a term  coined by Paul Ehrenfest in 1911. Another issue was that measuring $\rho$ at low frequencies was quite challenging and reliable results were only obtained by experimentalists in Berlin around 1900.

\medskip

The eventual  discovery of the exact formula of $F$ (and hence $\rho$) by Max Planck  in 1900 is  one of the most  consequential  events  in the  history of science.  It   heralded the beginning of the quantum era. Even more important than the mathematical  form of $F$   was     Planck's idea   of quantization of energy, which proved to be the most far-reaching.  Soon in the hands of Einstein and then others,  quantization became the universal  idea by which 
paradoxes of classical physics could be resolved one after  the other.

\medskip

Before Planck's  discovery,  two laws  were proposed  for thermal radiation.  As it turned out,  each was  only approximately correct in  a certain range of frequencies.  In fact  they  are approximations to  Planck's law for  high frequencies and low frequencies.    Let us recall them now. 

\vskip 0.5cm 
$\bullet$   The first   was  Wien's law, or Wien's approximation,  published by Wilhelm Wien in 1896 in the form\endnote{Wien, W. (1896). ``Ueber die Energievertheilung im Emissionsspectrum eines schwarzen Körpers". Annalen der Physik und Chemie. 58: 662. English translation: {\it On the division of energy in the emission-spectrum of a black body}.  Philosophical Magazine. Series 5. 43 (262): 214-220 (1897).} 
\begin{equation}\label{Wien}  F(x)=a\exp(-bx) \iff \rho (\nu ,T)=  a \nu^3  e^{\frac{- b \nu}{T}}, 
\end{equation}
  where $a$ and $b$ are constants that had to be determined experimentally. In fact in hindsight the Wien formula is a first appearance of the ratio $b$ of the Planck constant to the Boltzmann  constant and moreover of a transcendental function whose argument required a new universal constant! Note that in order to make use of a transcendental function it is mandatory that the variable be dimensionless, and this innocuous demand can be rightly understood as the root of quantum mechanics! Wien's derivation was mostly based on  educated guesswork. 
The Wien law  in fact rather accurately describes the blackbody radiation, but only   at high frequencies. 
  For   a short  time many, including Planck,     believed that it was the correct formula  for  all frequencies.  Planck even gave his own derivation of this  law from first principles  in a paper in 1899. For this reason   the Wien law  at one point was even called  the  Planck-Wien law.   
It was only at the end of 1900, for the derivation of his own radiation law, that Planck used the Boltzmann idea of entropy in statistical mechanics as the logarithm of the number of  microstates,  and explicitly introduced  the formula   
$$S=  k \log W$$ 
for entropy for the first time.  In doing this he was of course much influenced by Boltzmann's kinetic theory of gases and his approach to entropy.

\medskip

With  advances in measurement techniques,  experimentalists were able   to make decisive measurements  at  low frequencies in the summer of 1900. Then it became clear that Wien's law badly fails at low frequencies and should be abandoned. 
 Note that Planck's constant $h$ is missing in Wien's law. This is not surprising since the formula is a pre-quantum-era formula anyhow. But later it was found that  the constants $a$ and $b$ can indeed be expressed in terms of $h$, which allows  one   to write the  Wien law  as 
\begin{equation}\label{eq: PlanckWien} \rho (\nu ,T)= \frac {2 h\nu ^{3}}{c^{2}}e^{- \frac {h\nu }{kT}},
\end{equation}
 where  $k$ is Boltzmann's constant, and $c$ is the speed of light.

\medskip

One interesting feature of  Wien's law is that although it is only an approximate law, nevertheless its total integral gives Stefan's $T^4$ power law, according to which the total power  $P$  radiated from one square meter of a black surface at temperature  $T$  goes as the fourth power of the absolute temperature. That is, 
$$ P=\sigma T^4,  $$
where 
$ \sigma$ is a constant. This law, first proposed by Stefan based on experimental data, can in fact be derived from Planck's law as well and hence is a correct law of nature.

  \medskip

\vskip 0.5cm

$\bullet$ The second radiation law to be proposed  was the Rayleigh-Jeans law. Lord Rayleigh found its dependence on $\nu^2 T$ in June 1900; its coefficient was obtained in 1905, by Rayleigh and by Jeans. Although it 
 agrees reasonably well  with experimental results at low frequencies,   it   strongly disagrees with measurements  at high frequencies.  In fact the formula  gives infinite total power, which is wrong, since the actual curve, at each temperature,  reaches a maximum at a  specific frequency and then falls off rapidly.  As we indicated before, this inconsistency between observations and the predictions of classical physics at high frequencies is commonly known as the ultraviolet catastrophe. In any case the Rayleigh-Jeans radiation formula    is
\begin{equation} \rho (\nu ,T)=  \frac {2 k T\nu ^{2}}{c^{2}}, \label{RJ} 
\end{equation}
where $k$ is Boltzmann's constant. Again we note that  Planck's  constant is missing in this formula. 

\vskip 0.5cm

 It was against this backdrop of confusion and contradictory theories  that Max Planck  pursued the problem of thermal radiation, on which he had been working since about 1894. As we said before, he first believed that  Wien's law was correct for all frequencies.  But things were not going to remain so for too long.  
In October  1900 his friend, the experimentalist  Heinrich Rubens, informed him of his measurements of thermal radiation  at small frequencies  done  in collaboration   with Ferdinand Kurlbaum in Berlin.  In particular their findings had definitely shown that  the so-called Planck-Wien formula  \eqref{eq: PlanckWien}  is wrong. 

\medskip 

On hearing this new result Planck rose to the challenge it posed to his reputation as one of the best theoreticians of his time.  He immediately started   working   feverishly to find the correct form of $\rho$. His first act was to propose a formula for the radiation curve for all frequencies, which he did almost immediately using heuristic guesswork.  As Rubens would find during the night after its announcement, his formula fit the data for   all temperatures and   frequencies. This was a remarkable discovery  by itself and Planck chose the best possible venue to announce it,  perhaps to protect his reputation from  
the forthcoming Kurlbaum-Rubens announcement.

\medskip

\begin{figure}[H]
\begin{center}
\includegraphics[scale=0.3]{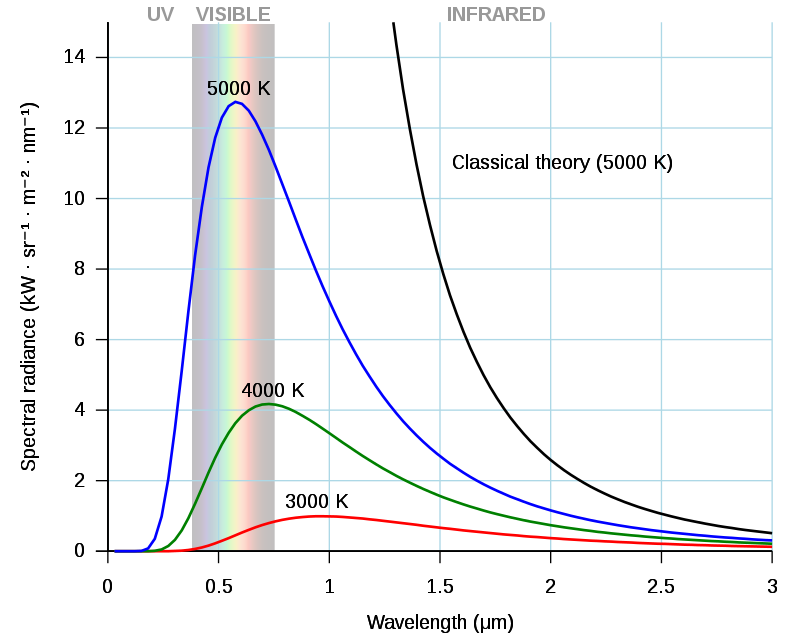}
\end{center}
\caption{Radiation curves for  various temperatures and wavelengths (Wikipedia).}
\end{figure}

\medskip

The meeting of the German Physical Society on the evening of  October 19, 1900, in Berlin,  must have been a very dramatic one.  At  the meeting,  Kurlbaum  first gave a report of his joint work with Rubens. Their  measurements  clearly had shown  that the Planck-Wien formula badly fails for  small frequencies.  Next,  Planck spoke and during his talk he unveiled his celebrated radiation formula for the first time. During the following night, Rubens compared it with his measurements and found that it agreed with them.
   This perhaps saved Planck's reputation  in a potentially damaging situation.   But  the problem was not settled yet.  His derivation relied on heuristic guesswork, and the constants in the formula had to be
inserted by hand from experimental data.
 Planck at first simply had no way to relate these constants to other fundamental constants of nature.  Obviously more had to be done.

\medskip 

In fact Planck  himself was  not happy with his   sketchy  derivation of his law  and wanted to derive  the  formula from first principles.  It was during this search that quantum theory was born.  The  most novel  idea he introduced was   his {\it quantum of action principle},   according to which the energies available to a resonator in the cavity can  only be integral multiples  of this quantum of action times frequency. This quantization of energy  assumption, which Planck called an ``act of desperation,'' was a total break from  classical physics.  It took him only a little less than two months to complete the work, a period he called the
most strenuous of his life.
 Finally
Planck announced his method to derive his radiation law at a meeting of  the German Physical Society  on December 14, 1900, in Berlin.   This event and the paper which was published in 1901 mark  the  birth of quantum theory.

\medskip

Planck was a  conservative scientist. He introduced the quantum of action  idea quite reluctantly and only as a trick to save the situation. About this  work he later said: ``I did not give it much thought except for this: that I had to obtain a positive result, under any circumstances and at whatever cost.'' He added nothing essential to the idea of the quantum for almost five years after this work. During those years he even tried  hard, in vain of course,  to bypass the quantum hypothesis and find a classical argument. The Nobel Prize in Physics for 1918 was awarded to Max Karl Ernst Ludwig Planck ``in recognition of the services he rendered to the advancement of Physics by his discovery of energy quanta.'' 

\medskip

Let us now quickly review Planck's approach to deriving the radiation law.  The quantization of energy is introduced in his December 1900 talk as follows: 
 \begin{quotation} \noindent  {\it ``We consider, however---this is the most essential point of the
whole calculation---[the energy] $E$ to be composed of a very
definite number of equal parts and use thereto the constant of
nature $h = 6.55 \times 10^{- 27}$ erg-sec. This constant multiplied by
the common frequency $ \nu$ \dots\ gives us the energy element $\varepsilon$."}
\end{quotation}

Planck's derivation and his calculation were  presented in a paper that was published in 1901. It is certainly worthwhile to read a few paragraphs of this historic paper.

\begin{quotation}
\noindent {\it ``In any case the theory requires a correction, and I shall attempt in the following to accomplish this on the basis of the theory of electromagnetic radiation which I developed. For this purpose it will be necessary first to find in the set of conditions leading to Wien's energy distribution law that term which can be changed; thereafter it will be a matter of removing this term from the set and making an appropriate substitution for it."}\footnote{Max Planck, {\it On the Law of Distribution of Energy in the Normal Spectrum,} Annalen der Physik, vol. 4 (1901).}
\end{quotation}

And a few paragraphs later he gives his now famous quantization condition:

\begin{quotation}
 \noindent {\it ``Moreover, it is necessary to interpret $U_N$ [the vibrational energy of $N$  oscillators] not as a continuous, infinitely divisible quantity, but as a discrete quantity composed of an integral number of finite equal parts. Let us call each such part the energy element $\varepsilon$; consequently we must set
$$ U_N= P \varepsilon$$
where $P$ represents a large integer generally, while the value of $\varepsilon$ is yet uncertain."}
\end{quotation}
This equation (here $P$ is an integer, not the power above) is now usually expressed as Planck's quantization condition for the energy of an oscillator, 
$$ E_n = n h\nu, \quad \quad n=0, 1, \dots,$$
where $h$ is Planck's constant and $\nu$ is the frequency of the oscillator.

 \medskip

   Let us briefly sketch the derivation of Planck's law in its modern form, which counts the modes of the cavity as Rayleigh and Jeans had done, and as Debye did in 1910. Planck's own route was different: he obtained the energy $U$ of a resonator from the number of complexions, and passed to the energy density of the radiation by the relation $u=\frac{8\pi\nu^2}{c^3}U$, taken from his theory of resonators. Consider a system whose energy levels form  a discrete set of values $E_n, n=0, 1, \dots$.  According to Boltzmann, the average energy $\langle E\rangle$ of such a system in thermal equilibrium with a heat bath at  absolute temperature $T$ is given by  
$$\langle E\rangle = \sum_{n=0}^{\infty}  p_n E_n,$$
where 
$$ p_n= \frac{1}{Z} e^{-\beta E_n}$$
is the Boltzmann probability distribution 
and 
$$ Z (\beta)  =  \sum_{n=0}^{\infty}  e^{-\beta E_n}$$
is the partition function. Here $\beta = \frac{1}{kT}$, where $k$ is Boltzmann's constant. This Boltzmann distribution is in fact the unique distribution that maximizes the entropy
$$S = - k\sum_{n=0}^{\infty} p_n \log p_n$$
at fixed average energy. 
For $E_n$, the Planckian energy levels  given above,  the partition function and the average energy are easily calculated as
$$ Z (\beta)  = \sum_{n=0}^{\infty}  e^{-\beta n h \nu} = \frac{1}{1-e^{-\beta h \nu}}$$
and 
$$  \langle E\rangle = - \frac{\partial }{\partial \beta} \log Z(\beta) =\frac{h \nu}{e^{\beta h \nu} -1}.$$

\medskip 
It remains to compute the density of frequencies. Let us assume the blackbody  cavity is a cube with length $L$ and volume $V= L^3$.  Following Rayleigh and Jeans, we take it to be filled with standing electromagnetic waves $\sin(k_1x)\sin(k_2y)\sin(k_3z)$, where the wave vector $\mathbf k= (k_1, k_2, k_3)$  satisfies $k_j= n_j \pi /L, \, n_j =1, 2, \dots.$  The frequency  of this wave is $\nu = \frac{c}{2 \pi} |\mathbf k|,$ where $c$ is the speed of light. Let $N(\nu)$ be the number of these waves of frequency less than or equal to $\nu$. 
A simple calculation shows that the number of modes in $[\nu, \nu + \Delta \nu]$, counting the two polarizations, is approximately  
$$ 2 \Delta N = \frac{8 \pi V \nu^2 \Delta \nu}{c^3}, $$ 
where the factor of 2 is for the polarization of electromagnetic waves. It follows that the total cavity energy  in the interval 
$[\nu, \nu + \Delta \nu]$ is 
approximately 
$$ 2 \Delta N \langle E\rangle = \frac{8 \pi V h \nu^3 \Delta \nu}{c^3}\frac{1}{e^{h\nu /kT}-1}. $$ 
Dividing by the volume $V$ and by $\Delta \nu$ gives the spectral energy density, and multiplying it by $\frac{c}{4\pi}$ gives the radiance per unit area and per unit solid angle. From this we obtain Planck's   celebrated {\it blackbody radiation law} in the form 
\begin{equation}  \label{Planck}
 \rho (\nu, T)= \frac{2 h \nu^3}{c^2}\frac{1}{e^{h\nu /kT}-1},  
\end{equation}
where  $h$ is Planck's constant,  $k$ is Boltzmann's constant and $c$ is the speed of light. This is the formula announced by Planck on October 19, 1900, and derived in his December 14, 1900 talk at the German Physical Society. 
  
  \medskip 
   
  Now, had we assumed, as in classical theory, that the energy of an oscillator can take all values $x \in [0, \infty)$, the partition function for the system would have been expressed as an integral, not a sum,
  $$ Z (\beta)= \int_0^{\infty} e^{-\beta x} dx = \frac{1}{\beta},$$
  and the average energy of the oscillator would be  $\langle E\rangle = kT$, in conformity with the classical equipartition theorem of statistical mechanics. Then the rest of  the argument above would be the same and  would lead to  the Rayleigh-Jeans radiation formula \eqref{RJ}, and to the ultraviolet catastrophe.

  \medskip 
  
  Planck's  formula is the  culmination of a forty-year quest to find the exact mathematical form of a universal function  whose existence was conjectured by Kirchhoff in 1860. It gives the  spectral density of electromagnetic radiation emitted by a blackbody in thermal equilibrium at a given  temperature $T$.  
   Planck's formula  ushered in the arrival of a new form of mechanics,  quantum mechanics,  and the demise of the old mechanics. Years later, Planck commented on his work on blackbody radiation in his autobiography: 
   
   \begin{quotation} 
    \noindent {\it ``My   new universal radiation formula was submitted to the Berlin  Physical
Society, at the meeting on October 19, 1900. On the very day when
I formulated this law by using purely formal arguments, I began to devote
myself to the task of investing it with a true physical meaning. This
quest led  me to study the interrelation between entropy and probability.
Since the entropy $S$ is an additive magnitude, but the probability $W$ is a
multiplicative one, I simply postulated that
$$ S = k \cdot  \ln W,$$
where $k$ is a universal constant.  I found that $k$ represents the so-called
absolute gas constant. It is, understandably, often called Boltzmann’s constant.
However, this calls for the comment that Boltzmann (1844 - 1906)
never introduced this constant.

\medskip 

\noindent Now, as for the quantity $W$ with respect to radiation in a cavity, I found
that in order to interpret it as a probability, it was necessary to introduce
a universal constant which I called $h$. Since it had the physical dimension
of action (energy times time), I gave it the name elementary quantum of
action. Thus the nature of entropy as a measure of probability, in the sense
indicated by Boltzmann, was established in the domain of radiation, too.

\medskip 

\noindent While the significance of the quantum of action for the interrelation between
entropy and probability was established, the part played by the
new constant in general physical processes still remained an open question.
I therefore tried immediately to weld the elementary quantum of
action into the framework of classical theory. But in the face of all such
attempts, which continued for a number of years, this constant showed
itself to be obdurate. For it heralded the advent of something entirely unprecedented
(namely, quantum physics), and was destined to remodel basically
the physical outlook and thinking of man which, ever since Newton
(1643 - 1727) and Leibniz (1646 - 1716) laid the groundwork for infinitesimal
calculus, were founded on the assumption that all causal interactions in
nature are continuous.''}\endnote{M. Planck, {\it Wissenschaftliche Selbstbiographie}, Barth, Leipzig 1948. Quoted with translation 
in Zeidler, {\it Quantum Field Theory I}. } 
\end{quotation}

Finally let us say this.  Perhaps even more important than Planck's formula $E= h \nu$ is   Planck's constant $h$ itself. This constant   is the hallmark of quantum theory.  In fact there is   hardly any formula in quantum mechanics that does not involve $h$. To mention just a few, let us note that   Heisenberg's uncertainty relation, the commutation relations,   the Schr\"odinger, Heisenberg  and Dirac equations, and the Feynman path integral  all   need  $h$ in their formulations.   One can say
 quantum mechanics is where $h$ is.

\begin{figure}[H]
\begin{center}
\includegraphics[width=194bp]{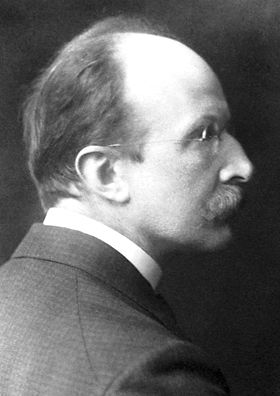}
\end{center}
\caption{Max Planck in 1918. Photo: AB Lagrelius \& Westphal.}
\end{figure}

\section{From Bose to Bose-Einstein: The origins of quantum statistics}
\label{BosEin1}
\begin{quote}
 {\it ``Bose’s derivation of Planck’s formula represents, in my opinion, a significant advance. The method used here also yields the quantum theory of the ideal gas, which I shall develop elsewhere."}\\
---Albert Einstein\footnote{Remarked by Einstein, who translated and published Bose’s manuscript,  in a translator’s note at the end of Bose's paper.}
\end{quote}

There was an issue with Planck's derivation of his law that took no less than 24 years to be resolved. This was first pointed out by Einstein.  Planck used classical electrodynamics to obtain the factor  $2  \nu^2 /c^2$  in his formula~\eqref{Planck}.  But mixing a classical argument with  a quantum one is not an ideal method.  Einstein  suggested that one should treat the problem as a gas of photons subject to rules of quantum theory, but the problem resisted a solution for many years. In  1924 the young Indian physicist  Satyendra  Nath Bose (1894-1974)  sent a paper to Einstein to be considered for publication in  Zeitschrift f\"ur Physik. The paper had already been rejected by  a British journal but Bose still wanted to publish it somehow. So he decided to publish it in a German journal and chose no less a  person than Einstein as an editor for this. In his letter to Einstein he  also asked Einstein to translate it into German for him.   This took quite a bit of  confidence,  or na\"{\i}vet\'e, for that matter. He submitted a rejected paper to a new journal through a much higher authority and  not only that, he asked him to translate  the paper from English to German for him! But it turned out that Bose did exactly the  right thing! Einstein endorsed its publication and the paper was published in the same year.\footnote{S. N. Bose, {\it Plancks Gesetz und Lichtquantenhypothese.} Z. Physik 26, 
178-181 (1924).} 

\medskip 

Upon reading the paper Einstein immediately understood  the depth of the groundbreaking idea introduced   by Bose in his paper. Bose indeed had treated the problem as a gas of photons, but following    new statistics as opposed to the  classical Maxwell-Boltzmann statistics. This was a truly quantum  gas now. Einstein realized that  the essential idea was  {\it indistinguishability}  of {\it identical particles}  in the new quantum world,  an idea that has no classical counterpart. In fact we invite  the reader to consider  how   this indistinguishability discovered by Bose and Einstein contradicts the naive idea that a collection of bosons forms a set in the sense of Cantor!

\begin{figure}[H]
\begin{center}
\includegraphics[width=\textwidth]{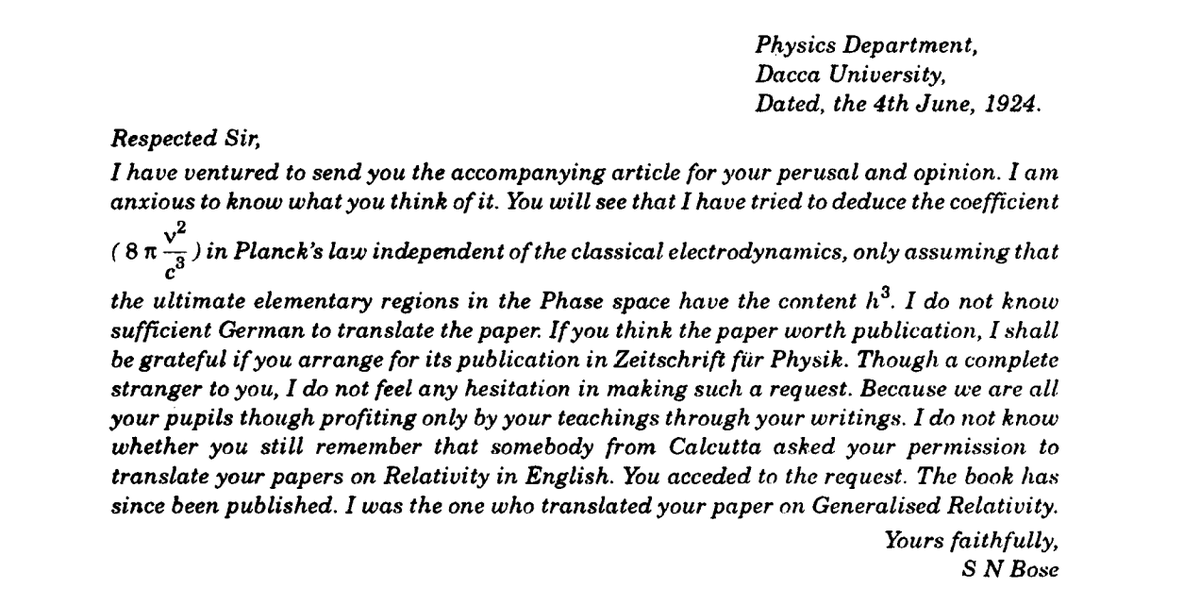}
\end{center}
\caption{Bose's  letter of June 4, 1924, to Einstein.}
\end{figure}

\medskip

Let us explain this crucial idea  of indistinguishability of identical quantum particles and its drastic effect on computing probabilities in a simple example. We shall treat the mathematical underpinnings of this idea later in this section.  Consider a pair of identical dice. Classically we believe we can distinguish them and label them as the first and second die. As a result,  there are a total of 36 possible outcomes when we throw them.  Let us call each outcome $(i, j)$ a {\it microstate}. The probability of getting a total of 10 (a {\it macrostate})  is thus 
$$ p_{\text{classic}}= \frac{3}{36}  \approx  0.083.$$
Now if our  dice are indistinguishable, then we have no right  to label them as the first or second and hence the total number of microstates will be 21 since  $(2,3)$ and $(3, 2)$, etc. are the same. If, as Bose assumed for light quanta, each of these 21 microstates is given the same probability, the probability of getting a 
total of $10$ will be increased  to  
$$ p_{\text{quantum}} = \frac{2}{21} \approx 0.095.$$
 In the case of particles like photons,   Einstein  pointed out that they can occupy the same quantum state  without any limitations, but  indistinguishability drastically decreases  the number of possible microstates  for a gas of photons. In his paper, Bose indeed derived the numerator in Planck's law by counting cells of volume $h^3$ in phase space, with two polarizations, and the denominator from this new statistics. This showed that, unlike classical particles treated by  Maxwell and Boltzmann which are always distinguishable, even if they are of the same kind, quantum mechanically they are not distinguishable. 
       
       \medskip 
     
Mathematically, to find the number of ways \(W\) of placing \(N\) indistinguishable photons into \(g\) quantum states (each state corresponding to a particular momentum and polarization), one uses the combinatorial expression for bosons:
\[
W = \binom{N + g - 1}{g - 1},
\]
leading to the Bose-Einstein distribution
for photons
\[
\langle n_\text{state} \rangle
= \frac{1}{\exp\left(\tfrac{E_\text{state}}{k T}\right) - 1}.
\]
Planck’s spectral distribution emerges naturally \emph{once} the photon gas is recognized as a Bose-Einstein gas.
Let us summarize  Planck's  and Bose's  approaches and compare them:

\begin{center}
\begin{tabular}{@{}llll@{}}
\textbf{} & \textbf{Planck (1900)} &   & \textbf{Bose (1924)} \\

& Oscillators (matter only) &  & Light as indistinguishable particles \\
 & Classical wave &  & Quantum statistical ensemble \\
 & Pragmatic, semiclassical &  & Fully quantum-statistical \\
 & Correct formula, unclear basis &  & Derives Planck's law from first principles \\

\end{tabular}
\end{center}

To summarize, Planck’s 1900 derivation, although successful in producing the correct blackbody formula, was partly \emph{ad hoc} in that it quantized the energy of material oscillators but did not truly quantize the electromagnetic field or introduce a new statistics for indistinguishable quanta. Einstein recognized that Planck’s semiclassical assumptions needed a deeper theoretical basis: a fully quantized field and a new counting procedure for indistinguishable particles. The new counting procedure (the quantized field had to wait for Dirac, in 1927) became explicit only with S.~N.~Bose’s work in 1924, which introduced Bose-Einstein statistics. That final step made Planck’s law not just an empirical success but a cornerstone of quantum theory.

\medskip

\begin{figure}[H]
\begin{center}
\includegraphics[scale=0.6]{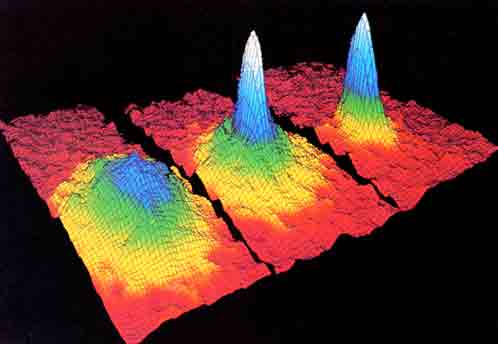}
\end{center}
\caption{A Bose-Einstein Condensate (BEC) is a  state of matter predicted by  Albert Einstein (1924-1925) based on  Bose's quantum statistics, where bosonic particles occupy the same quantum state at extremely low temperatures, forming a macroscopic quantum phenomenon. This was first experimentally observed in  1995  by  Eric Cornell and Carl Wieman, followed by Wolfgang Ketterle, leading to their 2001 Nobel Prize in 
Physics.   The above figure from  Wikipedia shows velocity-distribution data (3 views) for a gas of rubidium atoms, confirming the discovery of a new phase of matter, the Bose-Einstein Condensate. Left: just before the appearance of a Bose-Einstein Condensate. Center: just after the appearance of the Condensate. Right: after further evaporation, leaving a sample of nearly pure Condensate.    }\label{BECond}
\end{figure}

The  {\it Fermi-Dirac statistics} governs systems of indistinguishable particles that obey the Pauli exclusion principle,  namely, {\it fermions}, such as electrons, protons, and neutrons. The statistical framework was first introduced by  Enrico Fermi in 1926,  and independently   by Paul Dirac in his 1926 paper {\it “On the Theory of Quantum Mechanics”}.  As we shall see in more detail in the next chapter, in this seminal work Dirac formulated the rules for the occupation of quantum states by indistinguishable particles and related them to the antisymmetry of the wave function, which leads to the statistical distribution that now bears his and Fermi's names. A year later, in 1927, he laid the foundations of {\it quantum electrodynamics} with a {\it quantized field-theoretic approach}. This was one of the earliest uses of {\it second quantization} and was instrumental in the transition from the old quantum theory to modern quantum field theory.

\begin{figure}[H]
\begin{center}
\includegraphics[scale=0.4]{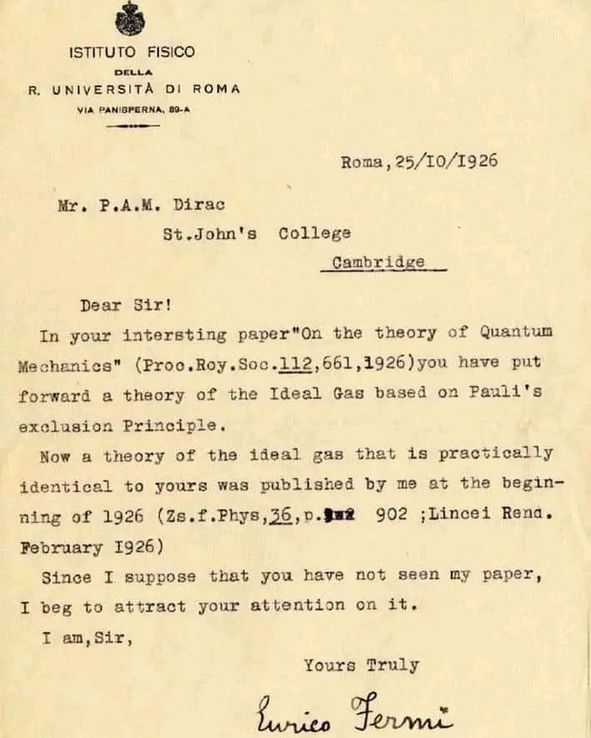}
\end{center}
\caption{A 1926 letter of Enrico Fermi to Paul Dirac on quantum statistics.    Dirac papers, Churchill Archives Centre, Cambridge, UK. }\label{FermiLetter}
\end{figure}

\medskip 

The symmetry of the wave function for a system of identical particles is most naturally understood from the topology of the configuration space rather than from the permutation group alone.
Consider $n\ge2$ identical particles moving in a manifold $M$. Their configuration space is not the Cartesian product $M^n$, but rather
\[
C_n(M)=\frac{M^n\setminus\Delta}{S_n},
\]
where $\Delta$ denotes the set of configurations in which two or more particles coincide. The removal of the diagonal, where two particles would collide, makes $S_n$ act freely, so that an exchange of particles becomes a loop in $C_n(M)$, which need not be contractible. Quantum wave functions are naturally defined on the universal covering space of $C_n(M)$, and, for scalar wave functions, the possible exchange statistics are determined by the one-dimensional unitary representations of the fundamental group
\[
\pi_1(C_n(M)),
\]
its unitary representations of higher dimension giving non-abelian statistics.

When $\dim M\ge3$ and $M$ is simply connected (for instance $M=\mathbb R^3$), one has
\[
\pi_1(C_n(M))\cong S_n,
\]
so the exchange group is simply the symmetric group. Since the abelianization of $S_n$ is
\[
S_n^{\mathrm{ab}}\cong\mathbb Z_2,
\]
there are only two one-dimensional unitary representations:
\[
\sigma\longmapsto 1,
\qquad
\sigma\longmapsto \operatorname{sgn}(\sigma).
\]
These correspond to symmetric (bosonic) and antisymmetric (fermionic) wave functions. In particular, the antisymmetry condition
\[
\psi(\ldots,x_i,\ldots,x_j,\ldots)
=
-\psi(\ldots,x_j,\ldots,x_i,\ldots)
\]
immediately implies
\[
\psi(\ldots,x,\ldots,x,\ldots)=0,
\]
where $\psi$ is extended by continuity to the diagonal and each $x_i$ includes the spin variable. This is the mathematical expression of the Pauli exclusion principle.

\medskip

The situation changes fundamentally in two dimensions. For $M=\mathbb R^2$, the fundamental group of the configuration space is no longer the symmetric group but the {\it braid group}\endnote{
The {\it Artin braid group} on $n$ strands, denoted by $B_n$, is the group generated by
\[
\sigma_1,\sigma_2,\ldots,\sigma_{n-1},
\]
subject to the defining relations
\[
\sigma_i\sigma_j=\sigma_j\sigma_i,
\qquad |i-j|\ge2,
\]
and
\[
\sigma_i\sigma_{i+1}\sigma_i
=
\sigma_{i+1}\sigma_i\sigma_{i+1},
\qquad
1\le i\le n-2.
\]
Geometrically, the generator $\sigma_i$ represents the  elementary braid in which the $i$-th strand crosses over the $(i+1)$-st strand. The group operation is given by concatenation of braids.
There is a natural surjective homomorphism
\[
\pi:B_n\longrightarrow S_n,
\qquad
\pi(\sigma_i)=(i\ i+1),
\]
which records the permutation of the endpoints of the strands. Its kernel is the \emph{pure braid group} $P_n$, yielding the short exact sequence
\[
1\longrightarrow P_n
\longrightarrow B_n
\overset{\pi}{\longrightarrow}
S_n
\longrightarrow 1.
\]
Thus, the braid group may be viewed as a refinement of the symmetric group, retaining not only the permutation of the strands but also the topological information contained in the manner in which they wind around one another.}:
\[
\pi_1(C_n(\mathbb R^2))\cong B_n.
\]
There is a natural surjective homomorphism
\[
B_n\longrightarrow S_n,
\]
which records only the underlying permutation while forgetting the braiding of the particle trajectories. Unlike the symmetric group, the braid group has infinite abelianization,
\[
B_n^{\mathrm{ab}}\cong\mathbb Z,
\]
and therefore admits a continuous family of one-dimensional unitary representations,
\[
\sigma_i\longmapsto e^{\mathrm i\theta},
\qquad
0\le\theta<2\pi,
\]
where $\sigma_i$ are the standard braid generators. Under an elementary exchange, the wave function transforms according to
\[
\psi\longmapsto e^{i\theta}\psi.
\]
The special values $\theta=0$ and $\theta=\pi$ recover bosons and fermions, while intermediate values give rise to particles with fractional statistics, known as \emph{anyons}.

\medskip

\medskip 

But  there is more to the distinction between  bosons and fermions. {\it The Spin-Statistics Theorem} is a foundational result in relativistic quantum field theory that establishes a deep and surprising connection between the intrinsic angular momentum (spin) of a particle and the statistical behavior it obeys. Specifically, it states that particles with integer spin—such as $0, 1, 2$, etc.—must obey Bose-Einstein statistics and hence have wave functions that are symmetric under the exchange of particles. These particles, known as bosons, can occupy the same quantum state, and the particles known to mediate forces are bosons (as in the case of photons or gluons). On the other hand, particles with half-integer spin, such as $\frac{1}{2}, \frac{3}{2}$, and so on, must obey Fermi-Dirac statistics, which means their wave functions are antisymmetric under particle exchange. These particles, called fermions, are subject to the Pauli exclusion principle, which forbids them from occupying the same quantum state and underpins the structure of matter  and the periodic table of elements (why electrons fill shells in a specific way).

\medskip 

The Spin-Statistics Theorem relies crucially on the principles of Lorentz invariance and causality, meaning that physical processes must respect the causal structure imposed by special relativity. Violating the spin-statistics connection would lead to inconsistencies such as negative probabilities or superluminal signaling. While the theorem is a rigorous result within the axioms of relativistic quantum field theory, it also has profound implications: it explains why electrons (fermions) form atomic shells, why photons (bosons) can crowd in great numbers into a single mode, as in a laser, and why the architecture of matter and interactions in our universe arises from the fundamental difference in how particles of different spin behave.\endnote{The Spin-Statistics Theorem can be rigorously proved using Bogoliubov's edge-of-the-wedge theorem within the context of axiomatic quantum field theory.  See: R. F. Streater and A. S. Wightman. {\it  PCT, Spin and Statistics, and All That,} W. A. Benjamin, New York, 1964. }

\medskip

There was yet another issue with the derivation of Planck's radiation law, admittedly a minor issue  from a physics standpoint but significant  for  
mathematics and its development. 
 Rayleigh and Jeans, whose classical count Debye used in 1910 to derive Planck's law,  had assumed that the  blackbody cavity is a cube and hence could easily derive an expression for the density of standing electromagnetic waves confined in the cavity. In 1910, H. A. Lorentz pointed out that there should be a similar formula for large frequencies for any geometry of the cavity, a formula whose leading-order term   would depend only on the volume of the cavity and not on its shape.  He challenged mathematicians to prove his conjecture. Despite Hilbert's pessimism that a proof would  not be found anytime soon, Hermann Weyl gave a proof of Lorentz's conjecture within a few months, a result  which is now known as Weyl's asymptotic law. As we shall see later,  Weyl's law eventually  led to the creation of a new subject in mathematics,  spectral geometry, which by itself is one of the cornerstones of noncommutative geometry. We shall discuss the emergence of spectral geometry and its implications in more detail in 
Section~\ref{WeylAsymptotic}.

\section{The old quantum theory}

\begin{quotation}
\noindent {\it ``We all agree that the so-called
quantum theory of today, although a useful device, is not a theory in the usual sense
of the word, in any case not a theory that can be developed coherently at present.
On the other hand \ldots\ classical mechanics \ldots\ can no longer be considered a sufficient
schema for the theoretical representation of all physical phenomena.''} \\
---Albert Einstein\endnote{Einstein, Solvay-1, in P. Langevin and M. de Broglie, “La Th\'eorie du Rayonnement
et les Quanta,” Paris: Gauthier-Villars, 1912, 30 October-3 November, 1911, p. 436. Cited in {\it The Quantum Structure of Space and Time}, Proceedings of Solvay 23.  }
\end{quotation}

In the years   1900  to 1925  many  of the implications and ramifications of Planck's quantization  of energy    were  worked out by physicists, first and foremost by  Einstein   and then by many others.   As we saw earlier, Planck himself was a reluctant revolutionary: he kept working on quantum theory, but long resisted Einstein's light quantum. In fact he tried, in vain of course, to find a justification for his quantum of action hypothesis  via  classical physics. But luckily, a few years later, in 1905, the torch was passed to the young Albert Einstein, who was indeed a true revolutionary thinker and believer in  Planck's  quantum idea and did much to extend it and to apply it to diverse problems besetting physics at that time.  

\medskip 

Einstein was indeed the first true quantum theorist who fully believed in its necessity.  His first spectacular application was the resolution of the photoelectric effect problem  in 1905. 
   He did it by quantizing   the electromagnetic radiation   in  his  theory of {\it light quanta} (later called  {\it photons}), and by  extending  Planck's  $E= h \nu$ formula to photons. With quantization of light he could  then brilliantly explain  the  photoelectric effect.  The 1921 Nobel Prize in Physics was awarded to 
Albert Einstein ``for his services to Theoretical Physics, and especially for his discovery of the law of the photoelectric effect.'' 

\medskip

Einstein    also made another  important contribution in 1907 when he gave the first quantum theory of solids. It was known for quite some time that the Dulong-Petit  law of  specific heats of solids fails at low temperatures.
Einstein's  quantum theory of specific heats   fit much better with experimental data at low temperatures. It also opened the way for a more precise theory at low temperatures by Peter Debye and his $T^3$ formula in 1912.  Einstein's early contributions to quantum theory,  more than those of any other physicist,   helped to establish  the  quantum theory as a viable and fundamental theory of nature.\footnote{For an excellent survey of Einstein's contribution to quantum physics see: Stone, A. D. (2013). {\it Einstein and the Quantum: The Quest of the Valiant Swabian.} Princeton University Press.}

\medskip 

This gradual coming of age and acceptance of quantum theory  in particular was evident in  the  first Solvay conference in 1911  on   ``radiation theory and the quanta.'' This was the first international conference of physicists invited to discuss one current problem. This conference is regarded as a turning point in the history of science. It was felt that quantum theory, though still in its infancy,  was an indispensable tool to tackle problems that classical physics had no solution for.  A major problem was to understand the structure of the atom and to see if quantum theory could shed any light on it.

\medskip 
To address  this problem,   in 1912 John William  Nicholson (1881-1955) introduced the quantization of angular momentum in units of $\frac{h}{2 \pi}$ in his attempt to give an atomic model based on quantum theory.  Then
 in 1913,   Niels Bohr  used  this  quantization of angular momentum   together   with a few  postulates to  derive the spectral lines of the hydrogen atom and Rydberg's  formula.  This is Bohr's celebrated atomic model for hydrogen. It was an \emph{ad hoc} theory in that it mixed quantum ideas with the classical idea of the orbit of a particle in motion. In fact  one of Bohr's postulates stated that  the electron in the hydrogen atom, when it  is not emitting or absorbing energy,  moves only in certain stationary orbits with a quantized angular momentum. This is usually expressed as 
$$L= n \hbar,$$
where $n=1, 2, 3, \dots$ is called the {\it principal quantum number}  and $\hbar= \frac{h}{2 \pi}$ is the reduced  Planck constant. From this Bohr derived 
 the  energy levels of hydrogen-like atoms for nuclei with \( Z \) protons: 

\[
E_n = -\frac{Z^2 R_E}{n^2},
\]
where $R_E = hcR_H \approx 13.6$ eV is the Rydberg energy, $R_H$ being the Rydberg constant of formula~(\ref{BalmerFormula}).   And thus, at long last, a derivation of Rydberg's formula for the spectral lines of the hydrogen atom, along with the Ritz-Rydberg combination principle, became possible (cf. formula~\eqref{BalmerFormula} in Section~\ref{BFRR}).

\medskip

Bohr's semiclassical theory of the hydrogen atom was reasonably successful, but  its extension     to  many-electron atoms by Sommerfeld  and others faced serious difficulties. It  could not account for spectroscopic data. This problem was only solved by the quantum mechanics of Heisenberg and Schr\"odinger as we shall see soon.

\medskip 

\begin{figure}[H]
\begin{center}
\includegraphics[scale=0.19]{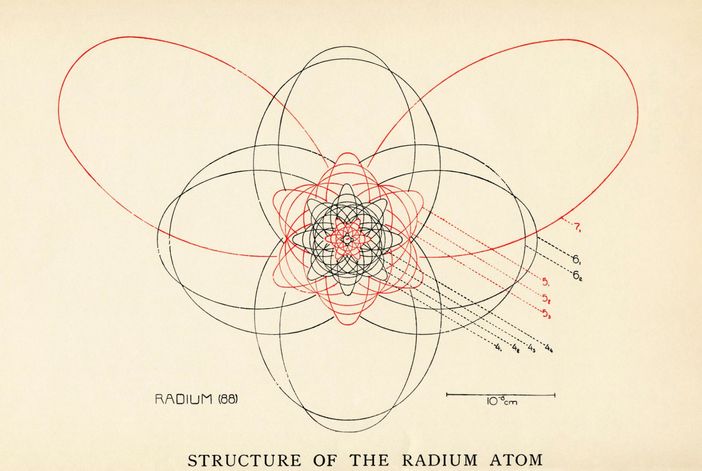}
\end{center}
\caption{Structure of the radium (88) atom according to  Bohr's  theory. Source:  The atom and the Bohr theory of its structure, an elementary presentation. H. A. Kramers and H. Holst, 1923.}
\end{figure}

In this regard we would like to mention Einstein's 1917 paper, \textit{Zum Quantensatz von Sommerfeld und Epstein}\endnote{A. Einstein,  {\it  Zum Quantensatz von Sommerfeld und Epstein.} Verhandlungen der Deutschen Physikalischen Gesellschaft 19 (1917), 82-92. }, in which he reformulated  the 
{\it Bohr-Sommerfeld quantization conditions} for an $n$-dimensional  system, expressed as
\[
\oint_{C_i}\sum_k p_k\,dq_k = n_i h, \quad i=1, \ldots, n,
\]
where \( p_i \) and \( q_i \) are conjugate momentum and coordinate variables,  \( n_i \) are quantum numbers related to the energy level of the system, and $C_i$  are $n$ independent closed  loops
 in an $n$-dimensional torus. He argued that this quantization scheme   is only suitable for  quantizing  {\it completely  integrable}  classical systems. 
 This paper also revealed limitations of the old quantum theory when applied to nonintegrable (chaotic) systems.  Einstein's work, after de Broglie and Schr\"odinger, was overlooked until Joseph Keller independently rediscovered his quantization scheme in 1958.

\medskip 

The significance of Einstein's contribution to understanding the quantization of chaos wasn't fully recognized until the early 1970s, largely due to Martin Gutzwiller's work.\endnote{See in particular: M. C.
Gutzwiller, {\it Chaos in Classical and Quantum Mechanics},
Springer-Verlag, New York (1990).}   Einstein identified a criterion to determine if a dynamical system could be quantized by the old quantum theory methods, noting that his approach failed for systems with fewer constants of motion than degrees of freedom, which are now termed nonintegrable or chaotic.

\medskip 

He distinguished between two types of orbits: type (a) with a finite number of momentum directions in a given neighborhood, and type (b) with an infinite number of momentum directions.  Einstein concluded that his quantum condition was incompatible with type (b) motion, which is characteristic of chaotic or ergodic systems.  These are the systems, Einstein noted, that are relevant in statistical mechanics.   This insight highlighted the fundamental difficulty of quantizing chaotic systems.
Today, Einstein's quantization scheme, with modifications by Brillouin and Keller, is known as the EBK method and is applicable to  regular or integrable systems (type (a) motion).  However, it fails for chaotic systems because their wave functions are not  ``smooth" in the way required by the EBK procedure. Gutzwiller later developed a new semiclassical approach for chaotic systems that does not attempt to find individual chaotic states but calculates the density of states from unstable periodic orbits.

\medskip 

Einstein's paper  can be regarded as the first paper ever on the problem of {\it quantum chaos}.  The  problem  is still with us  and,  despite many partial results,  no  satisfactory solution  has yet  been found.  Simply put, the problem asks:  what is the quantum signature of chaos? 
 Let us explain this point. Chaos in a classical dynamical system can be characterized qualitatively as  exponential  sensitivity to initial data, and quantitatively  via its  Lyapunov exponents. When one quantizes such a system, one can ask: how will its chaotic nature be reflected in its spectrum  or  in its  eigenfunctions? 
  Einstein's  work anticipated the need for a deeper mathematical structure, later realized in Hilbert space quantum mechanics, and laid the foundation for semiclassical methods central to quantum mechanics and quantum chaos.\endnote{For a nice review of this paper of Einstein see: {\it Einstein’s Unknown Insight and
the Problem of Quantizing Chaos} by A. Douglas Stone in Physics Today (American Institute of Physics),  August 2005,  37-43.}

\medskip

In 1924 the French physicist Louis de Broglie proposed the revolutionary idea of \textit{matter waves} in his doctoral thesis, introducing the concept that particles, such as electrons, can exhibit wave-like behavior. This hypothesis fundamentally altered our understanding of the microscopic world and laid the groundwork for quantum mechanics.
De Broglie suggested that any particle with momentum \(p\) is associated with a wavelength, now known as the \textit{de Broglie wavelength}, given by
\[
\lambda = \frac{h}{p},
\]
where \(h\) is Planck's constant. 
This idea bridged the gap between the wave-particle duality observed in light (photons),  which Einstein recognized in 1909, four years after proposing the light quanta in 1905, and the behavior of matter. De Broglie's hypothesis was experimentally validated in 1927 by the Davisson-Germer experiment, which demonstrated the diffraction of electrons—a property characteristic of waves. In early 1926, 
Erwin Schrödinger extended de Broglie's concept to formulate  his \textit{wave mechanics}, one of the two primary formulations of quantum mechanics. Schrödinger proposed that the behavior of particles could be described by a wave function \(\psi\), satisfying the \textit{Schrödinger equation}:
\[
i \hbar \frac{\partial \psi}{\partial t} = -\frac{\hbar^2}{2m} \nabla^2 \psi + V \psi,
\]
where 
   \(\hbar\) is the reduced Planck constant (\(h/2\pi\)),
  \(m\) is the mass of the particle, \(V\) is the potential energy, and 
 \(\nabla^2 \) represents the Laplace operator.

\medskip 

No discussion of quantum theory in the period 1900-1925 would be complete without mentioning  yet another major contribution of Einstein. 
In his 1917 paper \textit{Zur Quantentheorie der Strahlung}\endnote{Einstein, A. (1917).  {\it Zur Quantentheorie der Strahlung (On the Quantum Theory of Radiation)}. Physikalische Zeitschrift, 18, 121-128.}, Albert Einstein developed a statistical theory of radiation, introducing the processes of absorption, spontaneous emission, and stimulated emission. He proposed that the interaction between matter and radiation could be described using probabilities quantified by coefficients \( A_{21} \), \( B_{12} \), and \( B_{21} \). Einstein `demonstrated' that the equilibrium between these processes leads to Planck's law for blackbody radiation, linking the macroscopic properties of radiation to quantum mechanics. His key insight was the concept of stimulated emission, where an incoming photon induces an atom to emit a coherent photon. This principle became the basis for lasers and masers. Einstein’s work also highlighted the probabilistic nature of quantum transitions, influencing the later development of quantum mechanics and quantum electrodynamics.  
However, his treatment was semiclassical: while the atomic system was quantized, the radiation field was not yet quantized as a field.  A {\it fully quantum} treatment had to wait until 1927, and the breakthrough of  Paul A. M. Dirac, which will be discussed in the next chapter.

\begin{figure}[H]
\begin{center}
\includegraphics[scale=0.18]{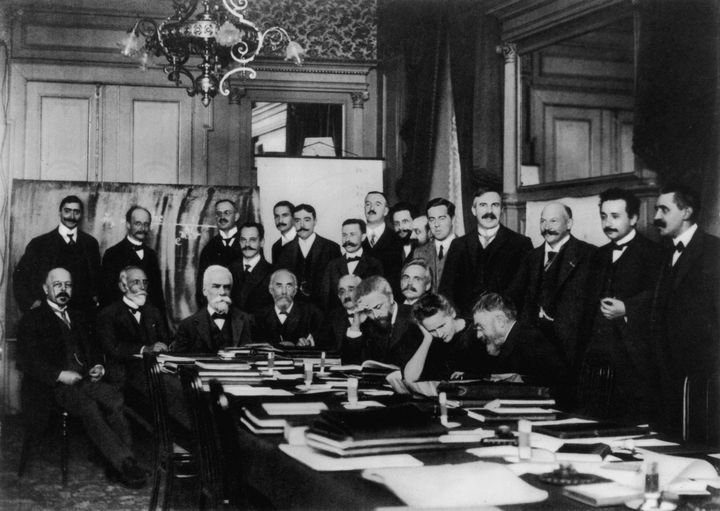}
\end{center}
\caption{A turning point for physics. The first Solvay conference  in 1911, Brussels, Belgium. Photo: Benjamin Couprie.}
\end{figure}

The developments between 1900 and 1925 are often referred to as the ``old quantum theory,"  a collection of ideas and models that were essentially semiclassical approximations to an as-yet-unknown, fully developed quantum theory.  The Poincaré-Einstein exchange during the 1911 Solvay conference, as recalled by Maurice de Broglie,   vividly captures the exploratory and tentative spirit of these early theories and their drastic departure from classical methods and classical thinking:
\begin{quotation}
\noindent {\it Poincar\'{e}  to Einstein: ``What mechanics are you using?''\\
Einstein: ``No Mechanics.''}
\end{quotation}
Historians differ on whether Poincaré's question concerned light quanta or relativistic mechanics.

This was in fact a period marked by the absence of solid mathematical foundations for quantum theory that would be comparable in rigor and elegance to the well-established structures of classical mechanics or classical electrodynamics. One reason for this, as eventually became clear, was the profound difference between the mathematical frameworks of classical and quantum mechanics. While classical mechanics is deeply rooted in geometric principles, quantum mechanics emerged as a theory grounded in the algebra of operators acting on a Hilbert space.
It was nothing short of miraculous that the correct mathematical structure for quantum mechanics was discovered in 1925. Interestingly, much of this mathematical framework,  particularly the theory of operators on Hilbert spaces, had already been developed by mathematicians in G\"{o}ttingen, notably David Hilbert and his students, during the first decade of the twentieth century. Remarkably, G\"{o}ttingen also became the birthplace of the first mathematical formulation of quantum mechanics.  It is to this groundbreaking development that we now turn in the following chapter.

 \newpage
\theendnotes
\setcounter{endnote}{0}

\chapter{The quantum theory}
\label{quantumtheory}

\section{Heisenberg and the birth of quantum mechanics }

\begin{quotation} 
\noindent {\it 
``I have the best of reasons  for being an admirer of Werner  Heisenberg.  He  and I were young research students at the same time, about the same age,
working on the same problem. Heisenberg succeeded where I failed. There was a
large mass of spectroscopic data accumulated at that time and Heisenberg found the
proper way of handling it. In doing so he started the golden age in theoretical physics,
and for a few years after that it was easy for any second rate student to do first rate
work.''} \\
―Paul Dirac\endnote{Paul Dirac. Quoted by Laurie M. Brown and Helmut Rechenberg in ``Reminiscences about a Great Physicist: Paul Adrien Maurice Dirac,'' 
edited by Behram N. Kursunoglu and Eugene Paul Wigner, Cambridge University Press, 1987, pp. 117-118.}
\end{quotation}

The first successful  approach to quantum  mechanics was developed by Werner Heisenberg in the summer of 1925.
It took several years and many people, including   Born, Jordan, Pauli and Dirac, to fully understand   and develop the fundamental ideas discovered by Heisenberg in his seminal 1925 paper.  On the mathematical side, we have two of Hilbert's  disciples,  Hermann Weyl and John von Neumann,  who  identified the algebra of operators on  a Hilbert space and   spectral theory  as the  mathematical structure      behind Heisenberg's  approach to quantum mechanics. This was a perfect confluence of mathematics and physics  on  par with casting  Newtonian mechanics in the language of infinitesimal calculus. As a result,  non-relativistic quantum mechanics was essentially completed   as a fully rigorous theory   by 1930 and entered into textbooks.

  \medskip

      Before we get to the thought processes of Heisenberg in his formulation of quantum mechanics, let us mention that a  rival theory was  developed in early 1926 by Schr\"odinger.  We now talk of  the Heisenberg and Schr\"odinger pictures of  quantum mechanics. They are in a sense dual to each other, but the Heisenberg picture is  more powerful and can be applied in situations where the Schr\"odinger picture is not applicable naturally.  This is essentially due to the fact that Heisenberg's picture  is algebraic and does not presuppose the existence of a Hilbert space.   Schr\"odinger's  approach, on the other hand, starts with a classical theory on a phase space, and  then 
a Hilbert space of `wave functions'  is defined  using  that  phase space through the process of quantization, which is  neither  well defined 
nor  unique.

\medskip 

\section{Heisenberg in Heligoland}

After completing his PhD in Munich with Arnold Sommerfeld as his thesis advisor, Werner Heisenberg  moved to G\"{o}ttingen in 1923.   In June 1925,  the 23-year-old Heisenberg retreated to Heligoland Island in the North Sea to rest and recover from a bout of hay fever. At that time Heisenberg was Max Born's assistant in G\"{o}ttingen and, like many other young physicists, was trying to find a new and more satisfactory mathematical formulation of quantum mechanics to replace the old quantum theory of Bohr and Sommerfeld.   While resting on the island he kept thinking about a  problem that had kept him busy in G\"{o}ttingen. It was during his  stay in Heligoland  that Heisenberg came across his formulation of quantum mechanics. Years later, in his autobiography,  he recalled the night that he finished his calculation by showing that the principle of conservation of energy holds in his new scheme.  He  was then  sure that he held the key to the enigma of the quantum. 
In July 1925 he wrote up  his results and  submitted a paper\footnote{W. Heisenberg, {\it \"{U}ber quantentheoretische Umdeutung kinematischer und mechanischer Beziehungen,}
Zeitschr. f. Phys. 33 (1925) 879-893. } 
 which ended the period of  old quantum theory and began the new era of quantum mechanics.

\begin{quotation}
\noindent {\it ``[...] Other than that, however, several calculations showed that the scheme seemed quite self-consistent. Hence I concentrated on demonstrating that the conservation law held, and one evening I reached the point where I was ready to determine the individual terms in the energy table, or, as we put it today, in the energy matrix, by what would now be considered an extremely clumsy series of calculations. When the first terms seemed to accord with the energy principle, I became rather excited, and I began to make countless arithmetical errors. As a result, it was almost three o'clock in the morning before the final result of my computations lay before me. The energy principle had held for all the terms, and I could no longer doubt the mathematical consistency and coherence of the kind of quantum mechanics to which my calculations pointed. At first, I was deeply alarmed. I had the feeling that, through the surface of atomic phenomena, I was looking at a strangely beautiful interior, and felt almost giddy at the thought that I now had to probe this wealth of mathematical structures nature had so generously spread out before me. I was far too excited to sleep, and so, as a new day dawned, I made for the southern tip of the island, where I had been longing to climb a rock jutting out into the sea. I now did so without too much trouble, and waited for the sun to rise."}\footnote{Werner Heisenberg, {\it Physics and Beyond}.}
\end{quotation}

Heisenberg's new approach to quantum mechanics is highlighted in the first lines of his    groundbreaking Heligoland paper
 ``On a quantum-theoretic reinterpretation of kinematical and mechanical relations," mentioned above: 

\begin{quote}{\it ``The present paper seeks to establish a basis for a quantum-theoretical mechanics founded exclusively upon relationships between quantities which in principle are observable."}\endnote{
Original German: ``In der Arbeit soll versucht werden, Grundlagen zu gewinnen für eine quantentheoretische Mechanik, die ausschließlich auf Beziehungen zwischen prinzipiell beobachtbaren Größen basiert ist." (W. Heisenberg, Zeitschrift für Physik 33 (1925), 879-893, abstract.)}
\end{quote}
The
emphasis on {\it observables}   was essential and 
meant to exclude the motion of an electron on a stationary orbit, as in Bohr's theory,  a motion whose understanding was
causing problems and which has never been observed.  The really important point was the new multiplication rule for observables proposed in the
paper. The logic went roughly as follows. Atomic spectroscopy, in particular the Ritz-Rydberg combination principle,   gives information only about the
transition between two stationary states. Thus all physical quantities, not just the frequencies,
should be labeled by a pair of numbers, say $(m, n)$, corresponding to the two energy levels:
$x_{mn}$, for the coordinate $x$; $p_{mn}$, for the momentum $p$, etc. In general the product of two such arrays  of numbers
 $A$ and $B$ is given
by a sum over all intermediate states $k$:
 \begin{equation}(AB)_{mn}= \sum_k A_{mk}B_{kn}, \label{Matrix1}
\end{equation}
while classically, observables are labeled by single states and  the product rule would look like 
\begin{equation} (AB)_n = A_n B_n.    \label{Cartesian}
\end{equation}

\medskip

 \begin{figure}[H]
\begin{center}
\includegraphics[scale=0.27]{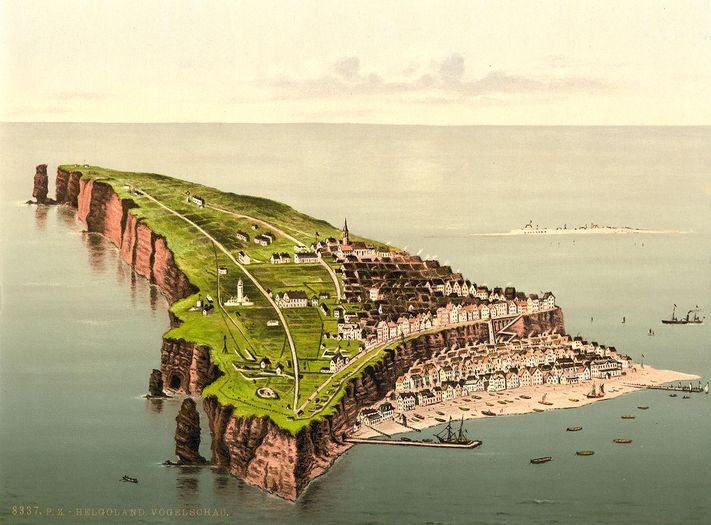}\\
\end{center}
\caption{Heligoland Island}
\end{figure}

\medskip

A key consequence of Heisenberg's discovery, and this worried  him a lot initially,  was  that  when manipulating the observable quantities for a microscopic system, the order of factors in a product plays a crucial role. Mathematically we  see that \eqref{Matrix1} defines a noncommutative product on doubly indexed quantum mechanical observables. When Heisenberg thought about all this he did not know about matrices and their product and he had to invent it on his own to represent the quantum mechanical observables. The commutativity of classical Cartesian coordinates as in \eqref{Cartesian} does not hold in the matrix algebra of `coordinates' on the phase space of a microscopic system.

\section{Heisenberg and the noncommutative algebra of observables }

As we already mentioned in the last section, the year 1925 is  an important  year in the history of quantum mechanics. In that year  four  papers were completed that cast the mathematical structure of quantum mechanics in a form that is still in use. These papers  are:  Heisenberg's July paper, Born and Jordan's September paper, Born-Heisenberg-Jordan's  November paper, and Dirac's November paper\endnote{These four papers are:  \begin{enumerate}
\item  Heisenberg, W. (1925). Über quantentheoretische Umdeutung kinematischer und mechanischer Beziehungen. Zeitschrift für Physik, 33, 879-893.
\item Born, M.,  Jordan, P. (1925). Zur Quantenmechanik. Zeitschrift für Physik, 34, 858-888. 
\item Born, M., Heisenberg, W., Jordan, P. (1926). Zur Quantenmechanik II. Zeitschrift für Physik, 35, 557-615. (Note: Though completed in late 1925, it was published in early 1926.)
\item Dirac, P. A. M. (1925). The fundamental equations of quantum mechanics. Proceedings of the Royal Society of London. Series A, 109(752), 642-653. \end{enumerate}}. These  papers together form  what is called Heisenberg's picture of quantum mechanics,  also known as  matrix mechanics. 

\medskip

 To appreciate Heisenberg's revolutionary  ideas in his  formulation of quantum mechanics,  let us
begin with the idea of phase space in classical mechanics.  
To determine the trajectory of a particle  in Newtonian mechanics  it is  necessary  and sufficient   to
know its initial position and  velocity. This is sometimes referred to as  the Newton-Laplace   principle of causal determinism. The  initial data for a system of just one particle
 forms a six-dimensional space,  three
coordinates of position and  three coordinates of velocity, or
 momentum $p=mv$. If we have a system of   $n$  particles, then we have  a  $6n$-dimensional space,  called the phase space of our classical  system. This is the kinematic part. To find out how the system actually evolves in time,   the dynamics of the system,  we need to know the forces acting on the system. This can be succinctly encoded as 
a function
on the phase space, called  the Hamiltonian,   which gives 
the energy of any state in the phase  space.  Classical mechanics  then prescribes the differential equations
that determine the trajectory  from the initial data and this Hamiltonian.  More precisely, the natural
structure of the phase space is  that of a symplectic manifold
$M  $ whose points represent  the states  of the  system.  The
Hamiltonian $ H$ is a function on $ M $ that serves
to  specify the evolution of every observable physical quantity,
that  is, of every function $ f $ on~$ M $, by the
equation
$$\dot {f}=\{f,H\},$$
where $ \{\hbox{~,~}\} $ denotes the  Poisson bracket\endnote{Given a classical phase space \((\mathbb{R}^{2n}, \omega)\) with the standard symplectic form \(\omega = \sum_{i=1}^n dp_i \wedge dq_i\),    the  {\it  Poisson bracket}  of functions \(f, g \in C^\infty(\mathbb{R}^{2n})\)  is defined as
\[
\{f, g\} = \sum_{i=1}^n \left( \frac{\partial f}{\partial q_i} \frac{\partial g}{\partial p_i} - \frac{\partial f}{\partial p_i} \frac{\partial g}{\partial q_i} \right).
\]}  and $\dot {f}$ is the time derivative of the observable $f$.   Heisenberg proposed a departure from classical mechanics by abandoning the concept of well-defined particle trajectories, replacing them with \textit{observable quantities} tied to measurable experimental data, such as the frequencies and intensities of emitted or absorbed radiation. Let us see how this was done.

\medskip

In classical mechanics, a periodic quantity \( x(t) \) (such as the position of an electron) can be represented by a Fourier series 
\[
x(t) = \sum_{\tau = -\infty}^{\infty} A_\tau e^{i \omega_\tau t}, 
\]
where \( \omega_\tau \) are integer multiples of a fundamental frequency.
Heisenberg proposed that in quantum mechanics, instead of a single frequency \( \omega_\tau \) for each \( \tau \), there are transition frequencies \( \omega(n, n - \alpha) \) corresponding to transitions between quantum states \( n \) and \( n - \alpha \). The classical Fourier coefficients \( A_\tau \) are replaced by ``quantum amplitudes'' \( A(n, n - \alpha) \).
He envisioned these ``quantum quantities'' as a set of complex coefficients indexed by two quantum numbers:
\[
X = \left\{ A(n, n - \alpha) e^{i \omega(n, n - \alpha) t} \right\}.
\]

The frequencies are given by the Bohr-Einstein frequency condition:
\[
\omega(n, n - \alpha) = \frac{1}{\hbar}(W_n - W_{n - \alpha}),
\]
where \( W_n \) are the energy levels of the stationary states.

\medskip 

Heisenberg introduced a new rule for the product of two quantum quantities. If \( X \) and \( Y \) have components \( X(n, n - \alpha) \) and \( Y(n, n - \beta) \), then their product \( Z = XY \) has the components:
\[
Z(n, n - \gamma) = \sum_{\alpha} X(n, n - \alpha) Y(n - \alpha, n - \gamma).
\]

This rule implies noncommutativity: \( XY \neq YX \) in general. Heisenberg found this product rule when calculating \( x^2(t) \). This product rule is precisely matrix multiplication, though Heisenberg did not initially recognize it as such. Born and Jordan later identified the underlying structure as matrix algebra.

\medskip 

Now the question is:  what is  the  quantum version of the classical action? In the old quantum theory, the action integral \( \oint p \, dq = J \) is quantized as \( J = nh \). Heisenberg proposed a reinterpretation that led to the quantum condition:
\[
\sum_{\alpha} \left( X(n, n - \alpha) P(n - \alpha, n) - P(n, n - \alpha) X(n - \alpha, n) \right) = i \hbar,
\]
where $X$ and $P$ are the arrays of position and momentum.

This expression is a precursor to the canonical commutation relation:
\[
[q, p] = qp - pq = i \hbar,
\]
where \( q \) and \( p \) are now understood as quantum operators (or infinite matrices).

\medskip 

Following Heisenberg, the papers of Born and Jordan and, independently, of Dirac reinterpreted classical equations of motion in terms of these quantum quantities. For example, the classical equation
$$ \frac{dq}{dt}=  \frac{\partial H}{\partial p} = \{q,H\}\,$$
was replaced by a quantum analogue 
$$ \frac{dq}{dt}=\,\frac{ i}{\hbar}(Hq-qH), $$
using the new product rule and frequency condition, yielding equations that resemble their classical counterparts but involve noncommuting quantum operators.  Heisenberg's framework was directly connected to measurable quantities. More precisely:
\begin{itemize}
    \item Spectral lines of atomic systems were explained as transitions between quantum states.
    \item The intensities and frequencies of these lines emerged naturally from the matrix elements.
\end{itemize}

The quantum system formulated in this way turns out to be significantly simpler than the old quantum theory.  By giving up  the notion of trajectory and hence the assumption of commutativity that underlies classical mechanics, one gains a substantial conceptual advantage. Although it departs from classical intuition, quantum mechanics compensates by offering a more tractable framework, closely aligned with empirical findings from spectroscopy.
In essence, the core shift in perspective involves the classical idea of an observable,  originally understood as a real-valued function defined on a set \( X \), that is, a map from \( X \) to \( \mathbb{R} \). Quantum mechanics replaces this with a more powerful concept: a selfadjoint operator on a Hilbert space. Importantly, the specific choice of Hilbert space is immaterial, since all infinite-dimensional separable Hilbert spaces are  isomorphic.

\medskip 

Werner Heisenberg received the Nobel Prize in Physics in 1933 for {\it ``the creation of quantum mechanics, the application of which has, inter alia, led to the discovery of the allotropic forms of hydrogen.”}  Although this award corresponded to the 1932 Nobel Prize, it was presented one year later due to a delay by the Nobel Committee. As a result, in 1933 two Nobel Prizes in Physics were awarded: the delayed 1932 prize to Heisenberg for quantum mechanics, and the 1933 prize to Erwin Schrödinger and Paul A. M. Dirac for their fundamental contributions to wave mechanics and the relativistic theory of the electron.

\medskip

To conclude this section, let us turn to Heisenberg’s own words in a letter to Max Born, written in acknowledgment of Born’s profound contributions to the work for which Heisenberg received the Nobel Prize.\footnote{See: Born, Max. {\it My Life:  Recollections of a Nobel Laureate.} New York: Charles Scribner’s Sons, 1978.}

\begin{quote}
{\it ``Zurich, 25 November 1933.

Dear Mr. Born,\\
If I have not written to you for such a long time, and have not thanked you for your congratulations, it was partly because of my rather bad conscience with respect to you. The fact that I am to receive the Nobel Prize alone, for work done in Göttingen in collaboration—you, Jordan and I—this fact depresses me and I hardly know what to write to you. I am, of course, glad that our common efforts are now appreciated, and I enjoy the recollection of the beautiful time of collaboration. I also believe that all good physicists know how great was your and Jordan’s contribution to the structure of quantum mechanics—and this remains unchanged by a wrong decision from outside. Yet I myself can do nothing but thank you again for all the fine collaboration, and feel a little ashamed.

With kind regards,\\
Yours,\\
W. Heisenberg."}

\end{quote}

\medskip

\section{The Heisenberg picture}
\label{HeisPic}

In the preceding section, we explored Heisenberg’s original formulation of quantum mechanics, in which observables are given a primary role, and the role of quantum states is significantly reduced,  so much so that the explicit introduction of a Hilbert space often becomes dispensable. A frequently cited textbook slogan contrasts the Heisenberg and Schrödinger pictures by noting that in the Heisenberg picture, observables evolve in time while states remain fixed, whereas in the Schrödinger picture, states evolve and observables are time-independent. While this   captures the formal distinction between the two pictures, it often obscures the deeper structural insight underlying Heisenberg’s approach. In fact, the Heisenberg picture can be considerably generalized and abstracted beyond its original formulation, providing a powerful framework for both quantum mechanics and quantum statistical mechanics. For this reason, we shall continue to refer to this broader conceptual framework as the Heisenberg picture and we shall give an outline of it in this section.

\medskip 

 Let us begin with a general  framework for describing the kinematics and dynamics of a quantum system in Heisenberg's picture. This framework may seem  idealized because of the use of $C^*$-algebras, which are tied  to  bounded operators, whereas, in  quantum systems,   observables are usually unbounded selfadjoint operators. To deal with this issue, one works with bounded functions of these observables, such as Weyl's $e^{isq}$ and $e^{itp}$; to reach infinitely many degrees of freedom, one can start with a finite-dimensional system, like a quantum spin chain on a finite lattice, and take its thermodynamic limit as the lattice size goes to infinity.  Let us now highlight the fundamental elements of the Heisenberg picture.

\begin{itemize}
\item The kinematics of a quantum system is given by  a $C^*$-algebra $A$ which we assume to have a unit. Selfadjoint elements of $A$ are called {\it observables.}
 {\it States} of the system are positive linear functionals  $\varphi: A \to \mathbb{C}$ such that $\varphi (1)=1$. Positivity simply means $\varphi(a^*a)\geq 0$ for all $a \in A$. The act of {\it measurement} is 
simply the evaluation map
$$ (a, \varphi) \mapsto \varphi (a).$$
More precisely, if the system is in the state $\varphi$ and we measure the observable $a$, the average value, or expectation value, of   $a$ is  given by $\varphi (a)$. In reality each time we measure $a$, the measuring device will register a point  in the spectrum of $a$. This is a random variable with expectation value $\varphi (a)$.

\item Dynamics is given by  a (strongly continuous) one-parameter group of automorphisms of
 $A$, 
 $$\alpha: \mathbb{R} \to \text{Aut}  (A). $$ This is the time evolution of the system.  While observables evolve in time according to $\alpha$, states remain fixed.  
\end{itemize}

To summarize, a {\it quantum system} in the Heisenberg picture   is simply a pair $(A, \alpha_t)$ where $A$ is  a $C^*$-algebra and $\alpha$ is a
(strongly continuous)  one-parameter group of automorphisms of $A$. We shall see soon how  the Hilbert space for a quantum system will emerge via the  GNS (Gelfand-Naimark-Segal) construction. 
Here is  a simple  example.   Let $A=M_n(\mathbb{C}),$  the algebra of $n\times n $ complex matrices.  Now any automorphism of $A=M_n(\mathbb{C})$ is inner and 
by  Stone's  theorem one knows that continuous one-parameter groups of  automorphisms of $A$  are of the form
 \begin{equation} \label{Stone}  \alpha_t (a)=e^{itH} a e^{-itH},
 \end{equation}
where $H$, the {\it Hamiltonian} of the system, is a selfadjoint matrix (in units where $\hbar=1$, as from now on). The Hamiltonian $H$ is unique up to an additive constant. What are the states of $A$ in this example?  
Let  $\rho \in A$ be a positive matrix with $\text{tr} (\rho)=1$, where $\text{tr}$ is the standard trace.   Such matrices, and
their infinite-dimensional analogues, are called {\it density matrices} or \index{density operators} {\it density operators} in quantum statistical
 mechanics. Then
\begin{equation} \label{denmat} \varphi (a)= \text{tr} (a \rho)
\end{equation}
defines a state on $A$.  It can be shown that any state on $A$ is obtained this way via a density matrix.

\medskip

For a more interesting example, let us consider the quantum Heisenberg spin chain. It is a chain of \( N \) spins, each with  spin \( S = \frac{1}{2} \). The local Hilbert space for each spin is \( \mathbb{C}^2 \), corresponding to the two states \( | \uparrow \rangle \) (spin up) and \( | \downarrow \rangle \) (spin down). 
The total Hilbert space for the spin chain is the tensor product:
\[
\mathcal{H} = (\mathbb{C}^2)^{\otimes N} = \mathbb{C}^{2^N}.
\]
This space represents all possible configurations of the \( N \) spins.
For each site \( j \), the spin operators \( S_j^x \), \( S_j^y \), and \( S_j^z \) act on the local Hilbert space \( \mathbb{C}^2 \) at site \( j \). These are defined in terms of the Pauli  spin matrices:
\[
S_j^x = \frac{\sigma_j^x}{2}, \quad S_j^y = \frac{\sigma_j^y}{2}, \quad S_j^z = \frac{\sigma_j^z}{2},
\]
where \( \sigma_j^x \), \( \sigma_j^y \), and \( \sigma_j^z \) are the Pauli matrices acting on the \( j \)-th spin.
The Hamiltonian for the Heisenberg spin chain is:
\[
H = J \sum_{j=1}^{N} \mathbf{S}_j \cdot \mathbf{S}_{j+1} = J \sum_{j=1}^{N} \left( S_j^x S_{j+1}^x + S_j^y S_{j+1}^y + S_j^z S_{j+1}^z \right),
\]
where
    \( J \) is the  coupling constant, and 
        \( J > 0 \) for  antiferromagnetic interactions, and 
       \( J < 0 \) for  ferromagnetic interactions. For simplicity, we assumed a 
     \text{periodic boundary condition:} \( \mathbf{S}_{N+1} = \mathbf{S}_1 \).

\medskip 

After these two examples, let us now go back to the general theory.  A state is called {\it pure} if it cannot be expressed as a non-trivial convex combination of two  states. Otherwise it is {\it mixed}. Given a density operator $\rho$, its spectral decomposition is
$$ \rho = \sum_{i=1}^{\infty}  \lambda_i P_i,$$
where the eigenvalues $\lambda_i$  are the distinct eigenvalues of $\rho$ and the projections $P_i$ are the corresponding  orthogonal   projections.  Then  clearly $\rho$ is pure if and only if $\rho $ is a rank-one projection. 
A state  $\varphi$ is said to be {\it faithful} if $\varphi
(aa^*)=0$ implies $a=0$. A {\it tracial state} is a state which is also a
trace, i.e., $\varphi (ab)= \varphi (ba)$ for all $a, b \in A$.  

\medskip 

 States are noncommutative analogues of probability measures, or distribution functions in classical statistical mechanics.  In fact  by the Riesz representation theorem,   for  a compact Hausdorff
space $X$ there is a one-to-one
correspondence between states on $C(X)$ and {\it regular} Borel probability measures
on $X$. To such a probability measure $\mu$ is associated the state  $\varphi$ defined by
\begin{equation}  \label{prob} \varphi (f)=\int_X f\,d\mu. 
\end{equation}
 The state $\varphi$ is pure if and only if $\mu =\delta_x$ is a Dirac
 measure for a point $x\in X$. We can think of \eqref{denmat}
 as a quantum analogue of $\eqref{prob}$.  

\medskip

Let $\pi : A \longrightarrow \mathcal{L}(\mathcal{H})$ be a {\it representation} of a unital $C^*$-algebra $A$ on  the Hilbert space $\mathcal{H}$. This simply means that $\pi$ is a
morphism of unital $C^*$-algebras. Let $x\in \mathcal{H}$ be a vector of length
one. Then
$$\varphi (a)=\langle \pi (a)x, \, x\rangle$$
defines a state on $A$, called a {\it vector state}. We shall  next   show  that any state on an abstract  $C^*$-algebra is a vector state. This is the content of the Gelfand-Naimark-Segal (GNS) construction.  Let $\varphi$ be a  state on $A$. Then
$$\langle a, \, b\rangle=\varphi (b^*a)$$
is a positive semi-definite sesquilinear  form on $A$. 
Let
$$N=\{ a\in A; \, \, \, \varphi (a^*a)=0\}.$$
It is easy to see 
that $N$ is a {\it closed left ideal}  of $A$. So  we obtain an
inner product on the quotient
space $A/N$:
$$\langle a+N, \, b+N \rangle:= \langle a, \, b\rangle.$$
Let $\mathcal{H}_{\varphi}$ denote the Hilbert space completion of $A/N$
under  this inner product.  Left multiplication  induces a bounded bilinear map $A \times A/N \to A/N$.  We denote its unique extension to
$\mathcal{H}_{\varphi}$ by
$$\pi_{\varphi} : A \longrightarrow \mathcal{L}(\mathcal{H}_{\varphi}).$$
The representation $(\pi_{\varphi}, \mathcal{H}_{\varphi})$  is the
GNS representation defined by the state $\varphi$. The state
$\varphi $ can be recovered from the representation
$(\pi_{\varphi}, \mathcal{H}_{\varphi})$ as a vector state as follows. Let
$ \Omega: = 1+N$ be the class of the unit of $A$ in $A/N$. It is called the \index{vacuum vector} {\it vacuum vector}. Then for all $a$ in $A$,
$$\varphi (a)=\langle \pi_{\varphi}(a)(\Omega), \,  \Omega \rangle.$$

Does  the GNS construction satisfy  a universal property? 
In fact it does: for any other representation  $\pi: A \to \mathcal{L} (\mathcal{H})$ such that
$ \varphi (a)=  \langle \pi (a)(v), \,  v\rangle $ for some unit vector
$v\in \mathcal{H}$, there is a unique  isometry $V: \mathcal{H}_{\varphi} \to \mathcal{H}$ such that $V\Omega = v$ and $\pi (a) V= V \pi_{\varphi}(a)$ for all $a \in A$.
The GNS representation $(\pi_{\varphi}, \mathcal{H}_{\varphi})$ may not be
{\it faithful}. It can, however, be shown that it is irreducible if and only if
$\varphi$ is a pure state.

\medskip

The equivalence of the Heisenberg and Schrödinger pictures in quantum mechanics is established by the fact that, when  a Hilbert space is available,  both yield the same expectation values for observables. In the Schrödinger picture, the state \( |\psi(t)\rangle \) evolves according to the time-dependent Schrödinger equation, 
\[
i \hbar \frac{\partial \psi}{\partial t} = H  \psi,
\]
while observables remain fixed. In the Heisenberg picture, the states remain constant, and instead, the observables evolve via the Heisenberg equation of motion, 
\[
\frac{dA(t)}{dt} = \frac{i}{\hbar} [H, A(t)]. 
\]
The key equivalence is given by the expectation value relation:
\[
\langle \psi(t) | A (0) | \psi(t) \rangle = \langle \psi(0) | A (t) | \psi(0) \rangle,
\]
where \( A (t) = U^\dagger(t) A (0) U(t) \) is the Heisenberg-evolved observable with \( U(t) = e^{-iHt/\hbar} \). This ensures that all measurable physical quantities remain the same in both pictures, preserving the consistency of quantum mechanics.

\medskip 

While this equivalence  is accurate, it often fails to convey the full power and generality of the Heisenberg picture, as we have outlined above.
Moreover, the relationship between the two pictures is not as straightforward as this simplified statement might suggest. In our formulation of the Heisenberg picture, the Hilbert space does not appear explicitly at the outset;   it emerges only after a state is chosen. This perspective allows for a quantum system to have multiple concrete realizations across different Hilbert spaces.
An additional advantage of this approach is its ability to unify the treatment of quantum mechanics and quantum statistical mechanics, offering a broader and more cohesive framework for understanding quantum systems.

\medskip

Some of the most important states are {\it equilibrium states}  in quantum statistical mechanics. Let us consider a quantum system with a Hamiltonian $H$  such that  the operator $ e^{-\beta H}$ for all  $\beta > 0$  is trace class.  In particular the  spectrum of $H$ must be discrete and bounded  from below. Let  $E_n, \, \, n=1, 2, \dots$ denote the energy levels of the system, repeated according to their multiplicity.    If we bring this system into thermal contact with a heat bath at inverse temperature $\beta =\frac{1}{k T},$ where $k$ is Boltzmann's constant, then one of the most important insights of statistical mechanics is that the equilibrium state of the system is given by the 
  \index{state!equilibrium} {\it Gibbs state}
  \begin{equation} \label{gist}
   \varphi (a) =\frac{1}{Z (\beta)} \, \text{Tr} \, (a e^{-\beta H})  \quad \quad a\in A,
   \end{equation}
  where the \index{partition function} {\it partition function} $Z$ is defined  by
  $$ Z (\beta) = \,\text{Tr}\, (e^{-\beta H}) = \sum_{n=1}^{\infty} e^{-\beta E_n}.$$
\begin{quote}
{\it ``This fundamental law is the summit of statistical mechanics, and the entire
subject is either the slide-down from this summit, as the principle is applied to
various cases, or the climb-up to where the fundamental law is derived and the
concepts of thermal equilibrium and temperature T clarified." } \\
 ---Richard Feynman\footnote{Richard Feynman. {\it Statistical Mechanics: A Set of Lectures.}}
\end{quote}

\medskip

One way to understand the Gibbs state \eqref{gist} is to invoke the {\it maximum entropy principle}: the Gibbs state is the unique state of maximum entropy at a fixed average energy
$$ \langle H \rangle: = \frac{1}{Z (\beta)} \, \text{Tr} \, (H e^{-\beta H}).$$
Here  by entropy we mean the von Neumann  entropy of a density operator $\rho$
 defined as 
$$ S(\rho) = -\text{Tr} (\rho \log \rho),$$
the maximum being reached at $\rho =  \frac{1}{Z (\beta)} \, e^{-\beta H}$.
We shall come back to this notion of entropy later in Section~\ref{VNEntropy1}. The proof of this variational principle via the method of Lagrange multipliers is straightforward.

\medskip

As fundamental as  Gibbs states are,  
they are not powerful enough to deal with interacting
systems with infinitely many  degrees of freedom   and in general they should be
replaced by Kubo-Martin-Schwinger (KMS)  equilibrium  states, which we describe now.

\medskip 

A major conceptual advance in the operator-algebraic formulation of quantum statistical mechanics was achieved by Rudolf Haag, Nico Hugenholtz, and Marinus Winnink in their 1967 adoption of the \emph{Kubo-Martin-Schwinger} (KMS) condition as the definition of equilibrium.  Building on earlier work in mathematical physics, they sought an intrinsic, representation-independent characterization of thermal equilibrium for infinite quantum systems, where the traditional Gibbs ensembles lose their meaning.  Their formulation expressed equilibrium directly in terms of the analytic properties of correlation functions with respect to the time evolution.  Let   $(A, \, \, \alpha_t)$ be a  quantum  system.  A state $\varphi:  A \to \mathbb{C}$
 is called a \index{KMS state}{\it KMS state at
 inverse temperature} $  \beta >0 $  if for all $a,  b  \in  A$  there
 exists a function $F_{a,b}(z)$ which is continuous and bounded on the
 closed
 strip $ 0 \leq \text{Im}\, z \leq \beta$ in the complex plane and holomorphic in the interior such
 that for all $t \in \mathbb{R}$
 $$ F_{a, b}(t)= \varphi (a \alpha_t (b)) \quad \quad \text{and} \quad
 \quad F_{a, b}(t+ i\beta)= \varphi (\alpha_t (b) a).$$
 This elegant criterion replaced the probabilistic definition of equilibrium by a purely algebraic one, independent of any particular representation on a Hilbert space.  
The Haag-Hugenholtz-Winnink framework not only provided a rigorous foundation for quantum statistical mechanics but also anticipated the modular structure later revealed by Tomita and Takesaki, where the KMS condition appears as the mathematical expression of thermal equilibrium in the language of operator algebras.
Let $A^{\rm an} \subset A$    denote the set of \index{analytic vector} {\it analytic
vectors} of $\alpha_t$ consisting of those elements $a\in A$ such
that $t\mapsto \alpha_t (a)$ extends to a holomorphic function on
$\mathbb{C}$. It is a fact  that $A^{\rm an}$ is a dense
$*$-subalgebra of $A$. Now the KMS condition is equivalent to a
\index{trace!twisted}  {\it twisted trace property} for $\varphi$: for all  analytic vectors
$a, b \in A^{\rm an}$ we have
$$ \varphi (b a) = \varphi (a \alpha_{i \beta } (b)).$$
It means that the two observables $a$ and $b$ can be swapped under the state $\varphi $, but it is necessary to replace the observable $b$ by what its evolution in time gives when time takes as its value the inverse temperature $\beta=1/kT$ multiplied by the pure imaginary number $i$. Thus formulated, the condition has only a heuristic meaning because we need the analytic continuation\footnote{Note  that the automorphism $\alpha_{i \beta }$ obtained by analytic continuation of  $\alpha_t$ to imaginary time (in fact imaginary
temperature!) is only densely defined.} to give a meaning to the evaluation  at $t=i\beta$, but this formulation perfectly translates the respective roles of the actors involved: the noncommutativity, the time and the inverse temperature multiplied by the pure imaginary number.

 \begin{figure}[H]
\begin{center}
\begin{tikzpicture}[x=1cm,y=1cm]
\fill[black!22] (0,-0.9) rectangle (10.6,0);
\fill[black!22] (0,3.2) rectangle (10.6,4.1);
\draw[line width=1pt] (0,0) -- (10.6,0);
\draw[line width=1pt] (0,3.2) -- (10.6,3.2);
\draw[line width=1pt] (4.6,0) -- (4.6,3.2);
\node[left] at (0,0) {${\rm Im}\, z = 0$};
\node[left] at (0,3.2) {${\rm Im}\, z = \beta$};
\node[above right] at (4.6,0) {$0$};
\node[below right] at (4.6,3.2) {$i\beta$};
\node[above left] at (10.5,0.05) {$F(t) = \varphi(a\,\alpha_t(b))$};
\node[below left] at (10.5,3.15) {$F(t+i\beta) = \varphi(\alpha_t(b)\,a)$};
\end{tikzpicture}
\end{center}
\caption{KMS condition}
\end{figure}
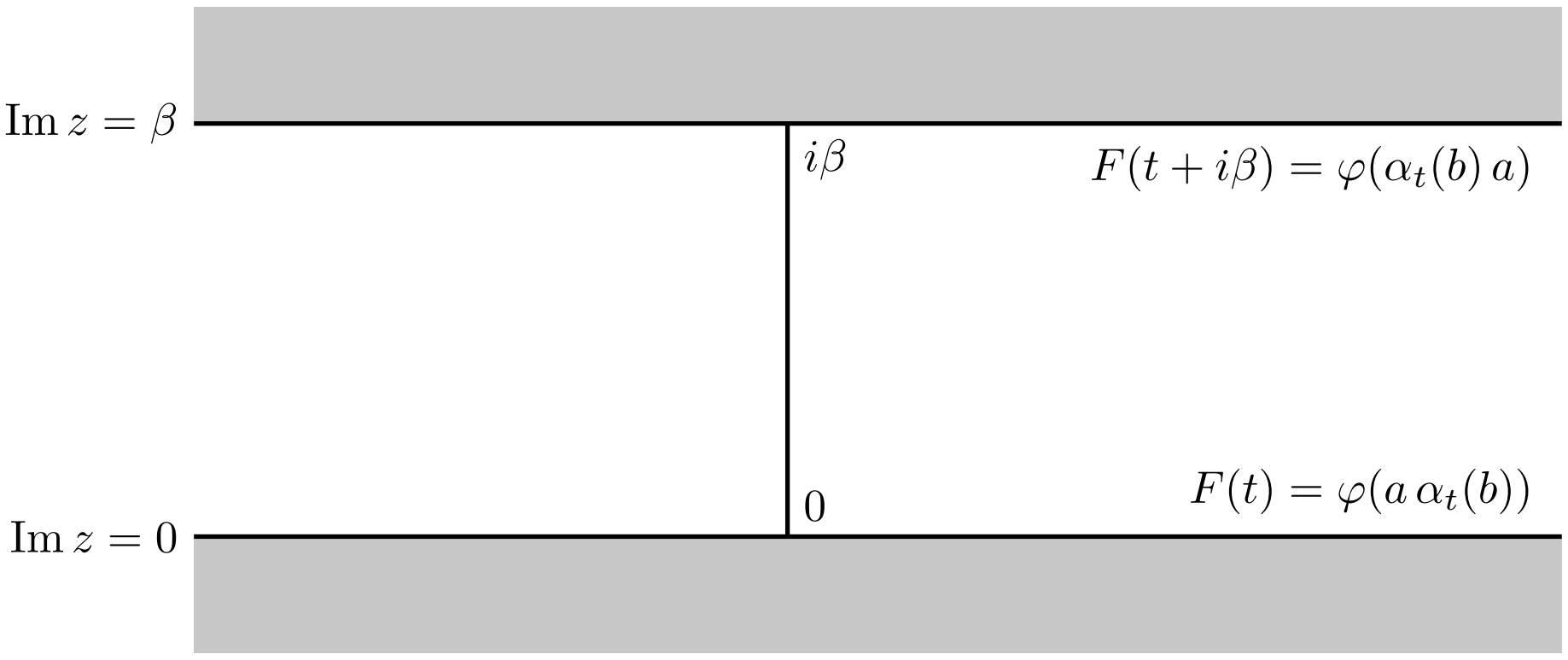

Any Gibbs state is a KMS state, but there are many interesting KMS states which are not Gibbs states, as we show next. 

\medskip 

Our first example is the \emph{Bost-Connes system} (BC-system). It is a quantum statistical mechanical system that encodes deep arithmetic information about the field of rational numbers \( \mathbb{Q} \). It was introduced by Jean-Benoît Bost and Alain Connes in a 1992 note, and in detail in 1995\endnote{For details see: Jean-Benoît Bost and Alain Connes,
Hecke Algebras, Type III Factors and Phase Transitions with Spontaneous Symmetry Breaking in Number Theory,
Selecta Mathematica, New Series, Volume 1, Issue 3 (1995), pp. 411-457.}. Formally, it is a \( C^* \)-dynamical system \( (\mathcal{A}, \alpha_t) \), where:

\begin{itemize}
    \item \( \mathcal{A} \) is a \( C^* \)-algebra associated with \( \mathbb{Q} \) and the action of the semigroup \( \mathbb{N}^\times \) on the group  \( \mathbb{Q}/\mathbb{Z} \),
    \item \( \alpha_t \) is a one-parameter group of automorphisms (the \emph{time evolution}) on \( \mathcal{A} \),
    \item The system exhibits a phase transition with spontaneous symmetry breaking, where the symmetry group is the Galois group \( \mathrm{Gal}(\mathbb{Q}^{\mathrm{ab}}/\mathbb{Q}) \).
\end{itemize}

The algebra \( \mathcal{A} \) is the crossed product:
\[
\mathcal{A} = C^*(\mathbb{Q}/\mathbb{Z}) \rtimes \mathbb{N}^\times,
\]
where \( C^*(\mathbb{Q}/\mathbb{Z}) \) is the group \( C^* \)-algebra of the abelian group \( \mathbb{Q}/\mathbb{Z} \), and \( \mathbb{N}^\times \) acts by endomorphisms. 

The time evolution \( \alpha_t \) is defined on generators by:
\[
\alpha_t(u_r) = u_r, \quad \alpha_t(\mu_n) = n^{it} \mu_n,
\]
where \( u_r \) (for \( r \in \mathbb{Q}/\mathbb{Z} \)) are unitary elements  encoding the additive group structure, and \( \mu_n \) (for \( n \in \mathbb{N}^\times \)) are isometries encoding the multiplicative semigroup action. The Bost-Connes system has the following features: 
\begin{itemize}
    \item The partition function of the system  is the  Riemann zeta function \( \zeta(\beta) \),
\[
Z(\beta) = \zeta(\beta).
\]
    \item There is a phase transition at inverse temperature \( \beta = 1 \).
    \item Below the critical temperature (\( \beta > 1 \)), the system exhibits spontaneous symmetry breaking, and the set of extremal KMS states is parameterized by embeddings of the maximal abelian extension \( \mathbb{Q}^{\mathrm{ab}} \) into \( \mathbb{C} \).
    \item The symmetry group is  \( \widehat{\mathbb{Z}}^\times \), the multiplicative group of the profinite  completion of the ring of integers; class field theory identifies it with \( \mathrm{Gal}(\mathbb{Q}^{\mathrm{ab}}/\mathbb{Q}) \).
\end{itemize}
When $\beta>1$, \textit{i.e.}, at low temperature, the extremal KMS$_\beta$ states are given by the Gibbs state formula. More precisely 
there exists an irreducible Hilbert space representation \( \pi_\rho \) of \( \mathcal{A} \) on \( \ell^2(\mathbb{N}) \), parameterized by arithmetic data, namely an embedding $\rho$  in $\C$ of the maximal abelian extension \( \mathbb{Q}^{\text{ab}} \) of $\Q$,  such that the time evolution \( \alpha_t \) is implemented by the selfadjoint operator
\[
H e_n = \log n \cdot e_n, \quad n \in \mathbb{N},
\]
where \( \{e_n\} \) is the standard orthonormal basis of \( \ell^2(\mathbb{N}) \).
The corresponding \emph{partition function} is given by the operator trace:
\[
Z(\beta) = \mathrm{Tr}(e^{-\beta H}) = \sum_{n=1}^\infty e^{-\beta \log n} = \sum_{n=1}^\infty \frac{1}{n^\beta} = \zeta(\beta),
\]
where \( \zeta(\beta) \) is the Riemann zeta function.

\medskip 

The Bost-Connes system provides a remarkable bridge between quantum statistical mechanics, noncommutative geometry, and number theory, illuminating the structure of the Galois group \( \mathrm{Gal}(\mathbb{Q}^{\mathrm{ab}}/\mathbb{Q}) \) through the thermodynamics of a noncommutative space.
The key role of the KMS condition as a generalization of Gibbs states appears when \( 0 < \beta \leq 1 \).   In that case no Gibbs states exist, but there exists a unique KMS$_\beta$ state, and the  associated representation gives a factor of type III$_1$. 
These KMS states are not Gibbs states, highlighting the more general and robust nature of the algebraic KMS framework in infinite systems.

\medskip 

To give another  example, consider the one-dimensional quantum  Ising model defined on the lattice \( \mathbb{Z} \), where at each site \( i \in \mathbb{Z} \), the algebra of observables is given by \( M_2(\mathbb{C}) \), the algebra of $2 \times 2$ complex matrices.  The total quasi-local observable algebra $\mathcal{A}$  is the norm closure of the algebra of local observables
\[
\bigcup_{\Lambda \subset \mathbb{Z} \text{ finite}} \bigotimes_{i \in \Lambda} M_2(\mathbb{C}).
\]

Let \( \sigma_i^x \) and \( \sigma_i^z \) be the usual Pauli matrices acting at site \( i \). The local Hamiltonian on a finite interval \( \Lambda \subset \mathbb{Z} \) is given by:
\[
H_\Lambda = - \sum_{i, i+1 \in \Lambda} \sigma_i^z \sigma_{i+1}^z - h \sum_{i \in \Lambda} \sigma_i^x,
\]
where \( h \in \mathbb{R} \) is the transverse magnetic field.
The finite-volume Gibbs state at inverse temperature \( \beta > 0 \) is given by:
\[
\omega_\Lambda^\beta(A) = \frac{\mathrm{Tr}(e^{-\beta H_\Lambda} A)}{\mathrm{Tr}(e^{-\beta H_\Lambda})}, \quad A \in \mathcal{A}_\Lambda,
\]
where $\mathcal{A}_\Lambda=\bigotimes_{i\in\Lambda}M_2(\mathbb{C})$.

In the thermodynamic limit \( \Lambda \to \mathbb{Z} \), the operator \( e^{-\beta H_\Lambda} \) no longer yields a trace-class operator due to the infinite tensor product; hence the Gibbs state is not well defined in the conventional sense.
Nevertheless, we can define a dynamics \( \alpha_t \) on \( \mathcal{A} \) via a limit of local automorphisms, and
 a state \( \varphi \) on \( \mathcal{A} \)  which satisfies the KMS condition.\endnote{For more details see:  O. Bratteli and D. W. Robinson, \textit{Operator Algebras and Quantum Statistical Mechanics II}, Chapter 5. }

\medskip

 \section{Dirac and quantum algebra }
 \label{DiracQA}

\begin{quote}
{\it ``Non-euclidean geometry and non-commutative algebra, which were at one time considered to be
purely fictions of the mind and pastimes for logical thinkers, have now been found
to be very necessary for the description of general facts of the physical world. It
seems likely that this process of increasing abstraction will continue in the future
and that advance in physics is to be associated with a continual modification and
generalisation of the axioms at the base of the mathematics rather than with a
logical development of any one mathematical scheme on a fixed foundation."}\\
―P. A. M. Dirac\endnote{P. A. M. Dirac, 
 Quantised singularities in the electromagnetic field, Proc. Roy. Soc. Lond., A133, 60-72,
(1931).}

\end{quote}

As discussed in the preceding  sections, quantum mechanics was discovered by Heisenberg in 1925 and, shortly thereafter, reformulated by Schr\"odinger  in 1926. The theory quickly evolved through the contributions of many physicists, including Born, Jordan, and Heisenberg in 
G\"{o}ttingen, as well as Dirac in Cambridge. Challenges arose, however, when physicists attempted to develop a quantum mechanical theory of electromagnetic radiation, known as quantum electrodynamics. In this section and the next two, we review Dirac's fundamental  contributions to the subject, culminating in his crowning achievement: the Dirac equation for the relativistic electron. As we will see, when this equation is properly reformulated within the framework of Riemannian manifolds, it serves as a stepping stone into the realm of noncommutative spaces.

\medskip

In his very first paper on quantum mechanics,\footnote{P.  A.  M.  Dirac,  {\it The Fundamental Equations of Quantum Mechanics,} Proceedings of the Royal Society, December 1925.} written while he was still a graduate student at St. John's College, Cambridge, and just months after Heisenberg’s groundbreaking work, Paul Dirac achieved a profound conceptual understanding of the mathematical structure of the new quantum mechanics and the problem of quantization. In many ways, he bridged quantum mechanics and classical mechanics as formulated by Hamilton. Reflecting on this years later, Dirac noted that the essence of quantum mechanics lies in its noncommutativity: transitioning from classical to quantum mechanics necessitates replacing the commutative algebra of classical observables with the noncommutative algebra of quantum observables. To wit, 
in classical mechanics, observables are typically functions on phase space, hence form a commutative algebra, whereas in quantum mechanics, they are operators acting on a Hilbert space and the algebra they form is noncommutative in general.  Dirac's groundbreaking {\it quantization rule}, introduced in his 1925 paper, postulated that under the quantization map, the classical Poisson bracket of functions on the phase space will  be replaced by the commutator of operators. However, as later developments revealed, it is generally impossible to enforce an exact correspondence between Poisson brackets and commutators for all observables. Instead, one must settle for an approximate correspondence.\endnote{For more on the limitations of a full-fledged exact correspondence and the so-called ``no-go theorems,'' see:  H. J. Groenewold, “On the Principles of Elementary Quantum Mechanics,” Physica, 1946.}

 \begin{figure}[H]
\begin{center}
\includegraphics[width=0.95\textwidth]{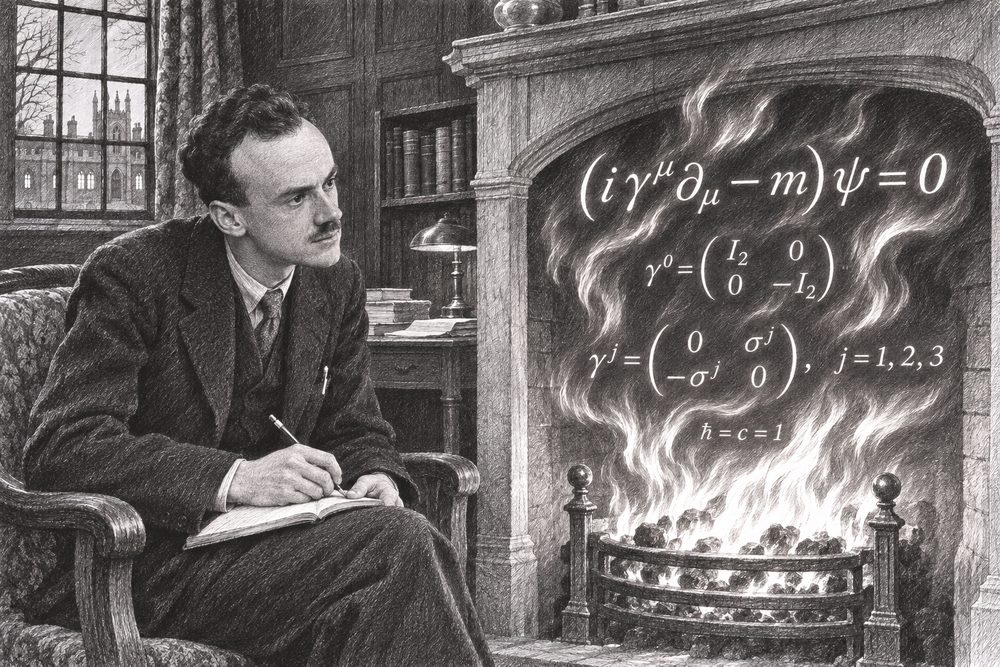}\\
\end{center}
\caption{An artistic rendering of P. A. M. Dirac contemplating his equation by the fireside.}
\end{figure}

The terms {\it quantum algebra, quantum variable, quantum differential}, and {\it quantum Poisson bracket}  were introduced for the first time in Dirac's seminal 1925 paper. These concepts have since become integral to the standard language of physicists and mathematicians. Building on Heisenberg's insights, Dirac argued that quantum variables (observables) are no longer labeled by a single index but must instead be labeled by a pair of indices, such as 
$x(n,m).$
Dirac proceeded to derive algebraic rules for the addition and multiplication of these quantum variables, ultimately formulating what we now recognize as a matrix algebra. Crucially, he recognized that these matrices need not be finite-dimensional; the indices 
$n$ and 
$m$ could take any integer value, reflecting the infinite-dimensional nature of quantum observables in general. He expressed the addition and multiplication of quantum variables in the following form:

$$ \{x+y\} (n, m) = x(n, m) + y(n, m),$$
$$ xy (n, m)   =   \sum_k  x(n, k) y(k, m),$$
and he noticed, as did Heisenberg before him, that for  quantum variables   in general
$$ xy(n, m) \neq yx(n,m).$$
That is,   the commutativity of multiplication fails.

\medskip 

Thinking of the matrix algebra as a replacement for the classical algebra of  observables,  he sets out to define rules of calculus for  these variables, to replace the classical infinitesimal calculus of Newton and Leibniz. This we can call a {\it quantized calculus}, or the beginning of it anyhow.  He defines a {\it quantum differential}  as an operation $\frac{d}{dv}$ (note that this is just a notation now)  on quantum variables that satisfies the rules
$$ \frac{d}{dv} (x+y)= \frac{d}{dv} (x) +\frac{d}{dv} (y),$$
and 
$$ \frac{d}{dv} (xy)  =\frac{d}{dv}  x \cdot y   + x    \frac{d}{dv} y.$$
Remarkably, he finds that the most general  quantum differential is of the form

$$ \frac{d x}{dv}  =  xa-ax = [x, a],$$
for a fixed quantum variable  $a$. 
In modern terms, Dirac  had shown that any {\it derivation} of a matrix algebra is {\it inner}.  He also noticed that the quantum differentials, unlike classical ones, do not enjoy the symmetry of second derivatives, a property of classical space that is intimately related to the  flatness of space:

$$ \frac{d^2 x}{dudv} \neq \frac{d^2 x}{dvdu}.$$
In fact, in classical differential geometry, the failure of commutativity of second  covariant derivatives measures the curvature of space. So,  by analogy,  the quantum algebra  of Dirac may be thought of as inherently curved thanks to its noncommutativity! 

\medskip 

For Dirac, the algebra of matrices has a universal character in the sense that any classical system can be quantized within this algebra. One just needs to replace the algebra of functions on the phase space by matrices in such a way that, besides  being linear, it satisfies  
$$ xy-yx = i \hbar \{x, y\},$$
that is, the quantum bracket should correspond to the Poisson bracket, up to a crucial multiplication by $i\hbar$. 
This is, however,  true only at a purely formal level and  a precise formulation of this principle for the canonical pair $p,q$, the so-called Dirac quantization rules,   had to wait for the introduction of Hilbert space theory and its algebra of operators into quantum mechanics by Weyl\endnote{The following memo was written in 1945 by Hermann Weyl to Frank Aydelotte, the director of the Institute for Advanced Study (IAS), on potential candidates for IAS.  
\begin{figure}[H]
\begin{center}
\includegraphics[scale=0.5]{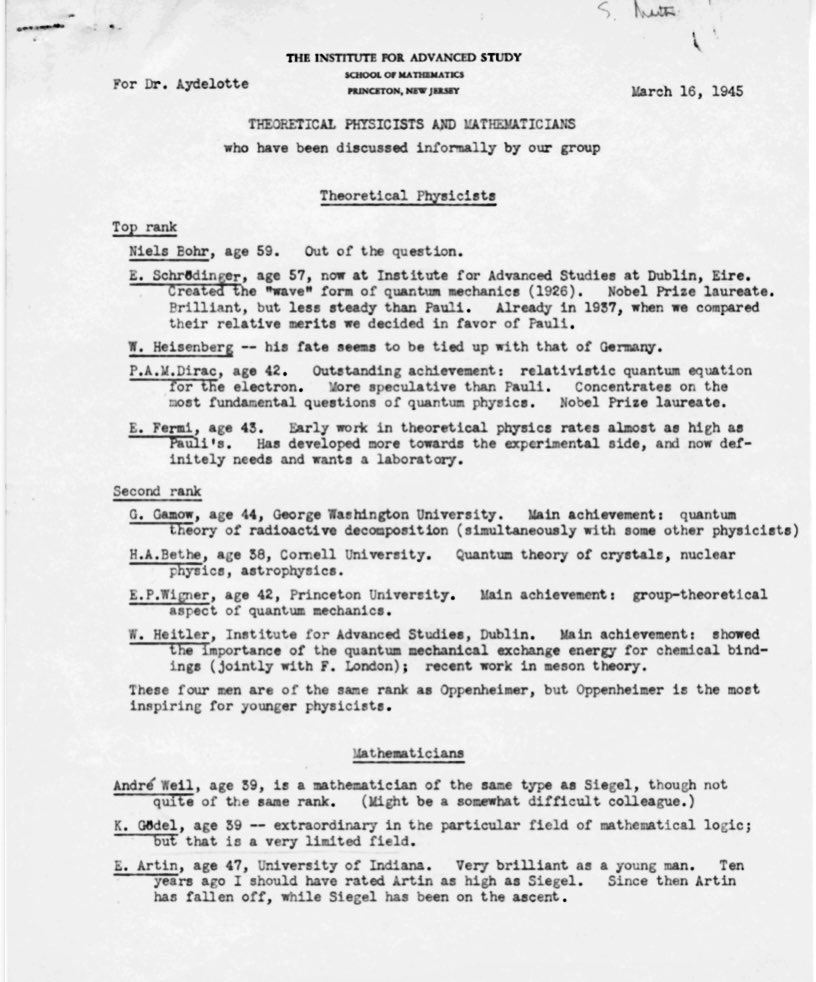}
\end{center}
\caption{Hermann Weyl's  appraisal for IAS   of top theoretical physicists and mathematicians in March 1945:\\
Bohr—Out of the question.\\
Dirac---Outstanding achievement: relativistic quantum equation for the electron. More speculative than Pauli. Concentrates on the most fundamental questions of quantum physics. Nobel Prize laureate.\\
Schrödinger—Created the “wave” form of quantum mechanics.\\
Heisenberg—Fate tied up with that of Germany.\\
Gödel—A very limited field.\\
Weil—Might be a somewhat difficult colleague.\\
(Hermann and Helene Weyl Collection within Institute for Advanced Study Archives.)}
\end{figure}}, and above all von Neumann around 1927\endnote{
The year 1927 marked a turning point in the formal development of quantum mechanics, thanks in large part to a trio of groundbreaking papers by John von Neumann. These works established a rigorous mathematical foundation for the new theory, introducing tools from functional analysis and operator theory to formalize the conceptual framework developed by physicists such as Heisenberg, Schrödinger, and Dirac. Below are the three landmark papers von Neumann published in that year:

\begin{itemize}
    \item J. von Neumann, \textit{Mathematische Begr\"undung der Quantenmechanik}, \textit{Nachrichten von der Gesellschaft der Wissenschaften zu G\"ottingen, Mathematisch-Physikalische Klasse}, 1927, pp. 1-57.\\
Translation: {\it Mathematical Foundation of Quantum Mechanics.}  This paper laid out the formalism of quantum mechanics using Hilbert space theory. It used the spectral theorem for selfadjoint operators as the foundation for quantum observables.
    
    \item J. von Neumann, \textit{Wahrscheinlichkeitstheoretischer Aufbau der Quantenmechanik}, \textit{Nachrichten von der Gesellschaft der Wissenschaften zu G\"ottingen, Mathematisch-Physikalische Klasse}, 1927, pp. 245-272.\\
Translation: {\it Probabilistic Construction of Quantum Mechanics.}  In this paper, von Neumann rigorously developed the statistical interpretation of quantum mechanics and introduced the density matrix, essential for describing mixed states.
    
    \item J. von Neumann, \textit{Thermodynamik quantenmechanischer Gesamtheiten}, \textit{Nachrichten von der Gesellschaft der Wissenschaften zu G\"ottingen, Mathematisch-Physikalische Klasse}, 1927, pp. 273-291.\\
Translation: {\it Thermodynamics of Quantum Mechanical Ensembles.} This is where von Neumann applied the density matrix to quantum statistical mechanics and introduced the entropy that now bears his name. It should be mentioned that in 1927, independently of von Neumann, Lev Landau introduced what is now called the reduced density matrix while studying radiative damping. He recognized that a subsystem need not have a wave function of its own, even when the composite system does. By summing over the other subsystem’s degrees of freedom, he obtained a matrix determining all expectation values for the subsystem of interest. This  construction is now expressed by the partial trace. Reference: L.~Landau,
``Das D\"ampfungsproblem in der Wellenmechanik,''
\emph{Zeitschrift f\"ur Physik} 45 (1927), 430-441.
\end{itemize}

These three papers  of von Neumann laid the groundwork for what would become the standard Hilbert space formulation of quantum theory, clarifying the roles of selfadjoint operators, spectral theory, and probability measures associated with quantum observables.
For a unified and expanded treatment of these ideas, von Neumann published a comprehensive monograph a few years later:

\begin{itemize}
    \item J. von Neumann, \textit{Mathematische Grundlagen der Quantenmechanik}, Springer, Berlin, 1932. 
    
    \textit{English translation:} \textit{Mathematical Foundations of Quantum Mechanics}, translated by Robert T. Beyer, Princeton University Press, 1955.
\end{itemize}

This monograph remains a seminal reference for the mathematical formulation of quantum mechanics and influenced generations of physicists and mathematicians.    

We should also add that the first German edition of Hermann Weyl’s {\it Gruppentheorie und Quantenmechanik}  (Group Theory and Quantum Mechanics) was published in 1928 by S. Hirzel Verlag in Leipzig.
This influential work introduced the powerful formalism of group representation theory into quantum mechanics, deeply impacting both physics and mathematics.}.  

\medskip 

Mathematical technicalities aside, Dirac's analysis of the quantum mechanics 
of Heisenberg and Born and Jordan, and his reinterpretation of it via Hamiltonian dynamics  are  still with us today.   In a precise sense Dirac's paper of 1925, his first paper on quantum mechanics, completed the approach initiated by  Heisenberg. Dirac's quantum equations of motion for canonical variables are 
$$ i \hbar \dot{p}= [p, H],    \quad i \hbar \dot{q} = [q, H],$$
where $H$ is the quantum Hamiltonian. From this  he easily derived the equations of motion  for any quantum observable  $A$:
$$ i \hbar \dot{A}= [A, H],$$
a  perfect quantum analogue of Hamilton's equations in classical  mechanics. Here $A$ can be any noncommutative function of $p$ and $q$. This equation,  now called {\it Heisenberg's equation},   appeared in Born and Jordan's paper and, independently, in Dirac's 1925 paper. To prove it, we can simply  apply the derivation property of differentiation and commutators on the two sides of the equation.

\medskip 

We can summarize Dirac's 1925 paper in one sentence: he linked Hamilton’s classical mechanics with Heisenberg’s quantum mechanics
and in doing so  he brought Heisenberg's work  into his  general scheme for quantum mechanics.
In his own words, 
\begin{quote} 
 {\it ``The correspondence between the quantum and classical theories lies not so much in the limiting agreement when $h\to 0$ as 
in the fact that the mathematical operations on the two theories obey in many cases
the same laws.''}
\end{quote}

\section{Dirac and quantum field theory }
 \label{DiracQFT}
A {\it fully quantum} treatment of the emission and absorption of radiation was achieved in 1927, when  Dirac published his groundbreaking paper:
{\it The Quantum Theory of the Emission and Absorption of Radiation}\endnote{ Proc. Roy. Soc. A \textbf{114} (1927) 243-265.}.
Dirac's paper gave the first quantum theory of radiation interacting with matter, the field itself having been quantized in 1925 by Born, Heisenberg and Jordan to compute the energy fluctuations of black-body radiation. This marked the beginning of what is now called {\it quantum electrodynamics (QED)}. The key elements of Dirac’s approach were:

\begin{itemize}
    \item The electromagnetic field is decomposed into modes, each of which is treated as a quantum harmonic oscillator.
    \item Each mode has associated creation and annihilation operators, $a^\dagger_{\mathbf{k}, \lambda}$ and $a_{\mathbf{k}, \lambda}$, corresponding to photon states.
    \item The Hamiltonian of the quantized radiation field is given by:
    \[
    \hat{H}_{\text{field}} = \sum_{\mathbf{k}, \lambda} \hbar \omega_{\mathbf{k}} \left( a^\dagger_{\mathbf{k}, \lambda} a_{\mathbf{k}, \lambda} + \tfrac{1}{2} \right),
    \]
    where $\mathbf{k}$ is the wavevector and $\lambda$ the polarization.
    \item The interaction between the atom and the field is treated via time-dependent perturbation theory.
\end{itemize}

Using this framework, Dirac was able to derive:
\begin{itemize}
    \item {\it Absorption}: transition of an atom from a lower to a higher energy level, accompanied by the annihilation of a photon.
    \item {\it Stimulated emission}: transition of an atom from a higher to a lower energy level, induced by incident radiation and accompanied by the creation of a photon.
    \item {\it Spontaneous emission}: transition of an atom from a higher to a lower energy level even in the absence of external radiation, due to the interaction with the vacuum fluctuations of the field.
\end{itemize}

This last point was particularly significant: spontaneous emission, which Einstein had originally postulated without a rigorous theoretical foundation, now emerged naturally from the framework of quantum field theory\endnote{The 1917 paper, reprinting his 1916 note, in which Albert Einstein developed the $A$ and $B$ coefficients, marking a foundational moment in the quantum theory of radiation, is the following:

Einstein, A.
{\it Zur Quantentheorie der Strahlung (On the Quantum Theory of Radiation)}, 
Physikalische Zeitschrift, 18 (1917), pp. 121-128.

In this paper, Einstein proposed the existence of spontaneous and stimulated emission processes, introducing what are now known as the Einstein $A$ and $B$ coefficients. His treatment was remarkably ahead of its time and laid the groundwork for later developments in quantum electrodynamics and the invention of the laser.}. In this new formalism, the photon is understood as a quantum of the electromagnetic field, with its creation and annihilation governed by specific operators acting on Fock space. Spontaneous emission, rather than being an ad hoc assumption, is now seen as a direct consequence of the quantization of the field, a phenomenon with no classical analogue. Furthermore, the Einstein $A$ and $B$ coefficients, once introduced heuristically, can now be derived from first principles within this formalism, reflecting a deeper and more unified understanding of radiative processes.

\medskip

Paul Dirac famously championed the role of mathematical beauty in physical theories, often considering it a guiding principle in his work. He believed that a theory's elegance and internal harmony were strong indicators of its truth, sometimes even prioritizing beauty over experimental agreement during its initial stages. Dirac's own contributions, such as the Dirac equation and the prediction of antimatter, to be discussed next, exemplified his conviction that the pursuit of beauty in mathematics could lead to profound physical insights. 

\begin{quote}
{\it ``God is a mathematician of a very high order, and He used very advanced mathematics in constructing the universe.''}\\
---P. A. M. Dirac, {\it The Evolution of the Physicist's Picture of Nature}, Scientific American, May 1963.
\end{quote}

\section{Dirac and the relativistic spinning electron} \label{DiracElectron}

\begin{quotation}
\noindent {\it ``I have an equation. Do you have one too?''}\\
 ―Dirac to Feynman.\footnote{Some say Feynman  should  have replied by asking Dirac:  Do you have a diagram?!}
\end{quotation}

{\it Spin} and {\it statistics} are two fundamental aspects of quantum mechanical matter, distinct from anything observed in classical physics. These concepts were understood  during a  crucial period around 1924-1926, contemporary with the formal mathematical framework of the quantum mechanics of  Heisenberg and Schr\"{o}dinger.  Unlike the quantization of classical angular momentum seen in orbital motion, electron spin represents an intrinsic quantum mechanical property without a classical analogue. Proposed by Uhlenbeck and Goudsmit in 1925 (the word spinor was introduced by Ehrenfest), electron spin was postulated to account for phenomena such as doublet lines in the hydrogen atom spectrum, and the spectrum of alkali metals, as well as   experimental results like those observed in the Stern-Gerlach experiment.

To account for electron spin within Schr\"odinger's  quantum mechanics, in 1927 Pauli introduced his two-component wave function $\psi$ for the electron 
$$ \psi = \begin{pmatrix} \psi_1\\ \psi_2
\end{pmatrix}$$
and the spin operator-vector
$$ {\bf S} = \frac{\hbar}{2} \sigma, $$
whose components act on the space of two-component spinors $\mathbb{C}^2$. Here  the vector
$$\sigma = (\sigma_x, \sigma_y, \sigma_z) $$
has components given by the   Pauli spin matrices 
$$
\sigma_x=\left(
\begin{matrix}
0 & 1 \\
1 & 0
\end{matrix}
\right) \; , \quad \sigma_y = \left(
\begin{matrix}
0 & -i \\
i & 0
\end{matrix}
\right) \; , \quad \sigma_z = \left(
\begin{matrix}
1 & 0 \\
0 & -1
\end{matrix}
\right). $$

\begin{figure}[H]
\begin{center}
\includegraphics[scale=0.3]{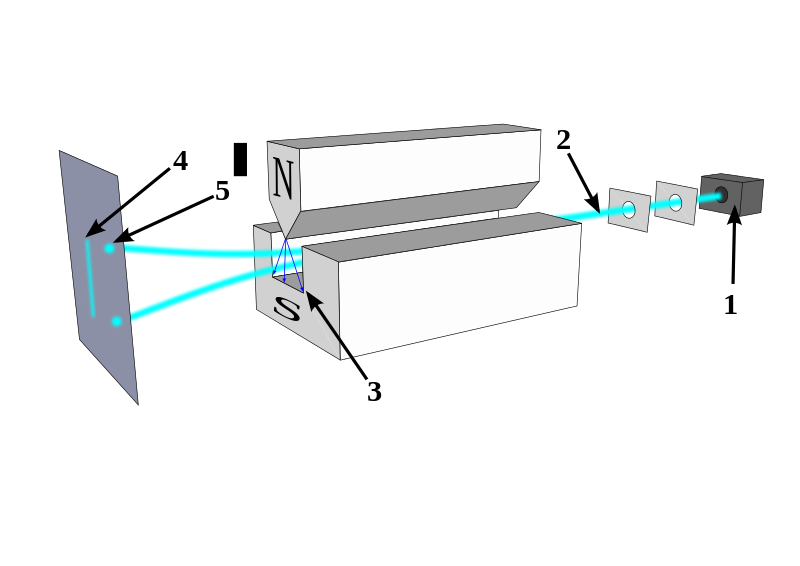}
\end{center}
\caption{Stern-Gerlach experiment: Deflection of silver atoms by an inhomogeneous magnetic field, up or down, depending on their spin (Wikipedia).}
\end{figure}

The spin magnetic moment of the electron can be expressed as 
$${\displaystyle {\boldsymbol {\mu }}_{\text{s}}=-g_{\rm {s}}\,\mu _{\text{B}}\,{\frac {~\mathbf {S} ~}{\hbar }},}$$
where $\mu_B = \frac{e\hbar}{2m_e}$ is the Bohr magneton. The Bohr magneton $\mu_B$ 
 is the fundamental scale from which  ${\boldsymbol {\mu }}_{\text{s}}$
is derived. 
The Pauli theory could not  predict the value of the spin g-factor $g_s$,  although it was experimentally  known that $g_s\approx 2$. Dirac's theory remarkably predicted a value of $g_s=2$. A more precise prediction could only be made  later via quantum electrodynamics.\footnote{The most accurate value for the spin g-factor has been experimentally  determined to have the value
$g/2=1.00115965218059(13)$ (X. Fan, T. G. Myers, B. A. D. Sukra and G. Gabrielse, Measurement of the Electron Magnetic Moment, Phys. Rev. Lett. 130 (2023), 071801).} The tiny ``anomalous” difference between $g_s$ and 2 validates QED and distinguishes $\mu_s$
 from Dirac's value $g=2$.
The total angular momentum operator  is ${\bf L}+{\bf S}$, where $\bf{L}$  is the orbital angular momentum operator.  It  acts  on the Hilbert space of two-component wave functions
$$ \mathcal{H}= L^2 (\mathbb{R}^3) \otimes \mathbb{C}^2.$$
Now Pauli's equation for the spinning electron in an electromagnetic field $(\phi, \mathbf{A})$ is simply the Schr\"odinger equation $i \hbar \dot{\psi}=
H \psi$, where the Pauli Hamiltonian is given by 
$$ H= \frac {1}{2m} ({\boldsymbol {\sigma }}\cdot (\mathbf {p} -q\mathbf {A} ))^{2}+q\phi. $$
Written with $({\boldsymbol\sigma}\cdot(\mathbf p-q\mathbf A))^2$, this Hamiltonian gives $g_s=2$: it is the nonrelativistic limit of Dirac's equation, Pauli having put $g_s$ in by hand. This is all  very well except for the fact that Pauli's   equation, like the original Schr\"odinger equation itself, is not relativistically  invariant.  Time and space are not on equal footing as  demanded by Einstein's theory of special relativity. The Schr\"odinger  equation is first order in the time derivative but
 second order in spatial derivatives.  
It was this  search for a  correct relativistically  invariant equation for an electron that  eventually led Dirac to his equation,  as we shall sketch next.

\medskip

Let us    quickly retrace Dirac's reasoning which  eventually led him to his remarkable equation. 
In fact   a  relativistically  invariant equation, namely the Klein-Gordon equation, had already been proposed before Dirac, around 1926-1927. It can be simply expressed as 
$$( \partial^2 + \kappa^2)\varphi =0,$$
where $\varphi$ is a {\it scalar field} representing the wave function of a  particle of mass $m,$ $\kappa= \frac{mc}{\hbar}$,  and 
$$ \partial^2= g^{\mu \nu} \partial_{\mu}\partial_{\nu}$$
is the d'Alembertian, or wave operator.  Also  $g^{\mu \nu} = g_{\mu \nu}$ is the Minkowski metric with  a diagonal matrix given by  $g^{00}= 1$ and $g^{jj}=-1$ for $j=1, 2, 3$.  
This  equation  is clearly relativistically  invariant and for $m=0$  reduces to  the classical  wave equation. Dirac did not like the Klein-Gordon equation on two grounds. First of all  the fact that it is second order in time  means that,  to solve it,  we need both the initial position and the initial velocity of the wave, unlike the Schr\"odinger equation where the initial position is enough;    and  the second point is that its conserved current  density  is not positive and as a result one does not have a probabilistic interpretation of the wave function.   But nevertheless,   the Klein-Gordon equation is simply the quantization of the famous Einstein energy equation 
$$ E^2 = c^2 p^2 + m^2 c^4$$
for a relativistic particle of rest mass $m$ and momentum vector $p$. In   fact  it is  obtained by standard quantization rules
$$ E \mapsto i\hbar \frac{\partial}{\partial t},  \quad \quad  p \mapsto -i\hbar \nabla, $$
and therefore a relativistic particle must satisfy the Klein-Gordon  equation in one form or another. 

\medskip

To fix these problems Dirac  took as  his  initial ansatz a first-order  equation of the form (to simplify the notation we now switch to natural units where $c= \hbar =1$)
\begin{equation} \label{DiracE}
( i \gamma^{\mu}\partial_{\mu} -m)\psi =0. 
\end{equation}
Acting on this equation with the operator
$( i \gamma^{\mu}\partial_{\mu} + m)$,  one sees  that if   the equation 
 $$ \partial^2 +m^2  = -( i \gamma^{\mu}\partial_{\mu} +m ) ( i \gamma^{\mu}\partial_{\mu} -m),$$
 or equivalently
 \begin{equation} \label{Laplaceroot}
 \partial^2= (\gamma^{\mu}\partial_{\mu})^2 
 , 
 \end{equation}
 holds, then a solution of Dirac's equation will be a solution of the Klein-Gordon equation as well. Now 
the above equation \eqref{Laplaceroot} is equivalent to the {\it Clifford algebra} relations
\begin{equation} \label{Clifford}
\{ \gamma^{\mu},  \gamma^{\nu} \} =  2 \, g^{\mu \nu}, \quad \mu, \nu =0, 1, 2, 3,
\end{equation}
where 
$$\{ \gamma^{\mu},  \gamma^{\nu} \}:= \gamma^{\mu} \gamma^{\nu} +\gamma^{\nu} \gamma^{\mu}.$$
 
 These relations were defined by the British mathematician William Kingdon Clifford (1845-1879) years before Dirac came across them independently\footnote{W. K. Clifford, {\it  Applications of Grassmann’s extensive algebra.}  Am. J. Math.,
1878.}. Having seen the usefulness of complex numbers and quaternions in geometry and physics,  Clifford,  joining Grassmann's algebra to the quaternions, was led to extend them  into what was called {\it hypercomplex numbers.} 

\medskip 

 Clearly there are no complex numbers that satisfy  equations \eqref{Clifford}, but as we discussed above, Pauli had already found  that a   similar set of equations 
$$ \sigma_i \sigma_j +\sigma_j \sigma_i = 2 \delta_{ij}, \quad i,j=1, 2, 3$$
is  satisfied by certain  $2 \times 2$  matrices, now  named after him,  namely  the Pauli spin matrices
$$
\sigma_1=\left(
\begin{matrix}
0 & 1 \\
1 & 0
\end{matrix}
\right) \; , \quad \sigma_2 = \left(
\begin{matrix}
0 & -i \\
i & 0
\end{matrix}
\right) \; , \quad \sigma_3 = \left(
\begin{matrix}
1 & 0 \\
0 & -1
\end{matrix}
\right). $$
So Dirac had indeed a clue as to where  to look for  solutions for those  
mysterious  $\gamma^{\mu}$  terms in his equation.  Looking then for matrices that would satisfy \eqref{Clifford}, he could easily convince himself that the smallest possible dimension   would be 4, and    he  gave an explicit solution, as matrices $\alpha^j$ and $\beta$ from which the matrices $\gamma^0=\beta$, $\gamma^j=\beta\alpha^j$ were formed later: 
$$
\gamma^0=\left(
\begin{matrix}
I & 0 \\
0 & -I
\end{matrix}
\right) \; , \quad \gamma^j = \left(
\begin{matrix}
0 & \sigma_j \\
-\sigma_j & 0 
\end{matrix}
\right) \quad \quad j=1, 2, 3.$$
They also satisfy the extra relations
$$   (\gamma^{\mu})^*  = (\gamma^{\mu})^{-1} =  \gamma_{\mu},$$ 
 where $\gamma_{\mu}: = g_{\mu \nu}\gamma^{\nu}$.
It can be shown that any other solution of \eqref{Clifford} by $4\times 4$ complex matrices is  of the form 
$$ B \gamma^{\mu} B^{-1}, \quad \mu = 0,1, 2, 3,$$
where $B$ is an invertible $4\times 4$ complex matrix.  This is like choosing an orthonormal  basis for the Minkowski metric on $\mathbb{R}^4$. The most popular choices  are the Dirac basis, which we just saw, the Weyl basis, which we shall see below,  
and the Majorana basis. 
The space $\mathbb{C}^4$ in which  the Dirac field $\psi$ takes  its values   is called the space of Dirac spinors,  and $\psi$ is  called a 
{\it spinor field.} But what is a spinor really,  and how does it differ from, say,  a vector?  To be sure $\mathbb{C}^4$ is a vector space, so what does the question really mean? 

\medskip 
 Well, spinors were first discovered in mathematics by \'Elie Cartan in 1913 in the course of his classification of irreducible representations of complex simple Lie algebras.  Cartan noticed that the complexified Lie algebra of the orthogonal group $SO(n)$ for $n\geq 3$ has  irreducible representations that are not integrable. That is, they cannot be realized as infinitesimal representations of the group itself. Those non-integrable irreducible representations of the Lie algebra of the rotation  group  are building blocks of spinors. As was understood later in the 1920s by Hermann Weyl, this non-integrability has a purely topological origin and stems from the fact that the rotation group is not simply connected and in fact its fundamental group is the simplest non-trivial group, namely the group with two elements  $\mathbb{Z}_2$. The {\it spin group} is then defined as  the universal cover  of the rotation group and we have a twofold covering map (for $n\geq 3$)
  $$ 1\longrightarrow \mathbb{Z}_2 \longrightarrow \text{Spin} (n) \longrightarrow \text{SO}(n) \longrightarrow 1.$$

  In the  particular case of  $n=3$ the group Spin(3) is explicitly realized as $SU(2)$ with an explicit twofold covering map
   $$ 1\longrightarrow \mathbb{Z}_2 \longrightarrow \text{SU} (2) \longrightarrow \text{SO}(3) \longrightarrow 1.$$
   The finite-dimensional irreducible complex representations $V_m$ of the Lie algebra $su(2)$ are labeled by half-integers 
   $m\in\{0,\frac12,1,\frac32,\dots\}$  with $\dim V_m = 2m+1$.  Its fundamental representation is 
   $V_{\frac{1}{2}} =\mathbb{C}^2$,  which is the space of Pauli spinors. In general we can think of the vector space $V_m$ as the space of spinors of spin $m$. So we have two  types of spinors so far: those with integer spin, and those with half-integer spin.  The so-called {\it Spin-Statistics Theorem} of quantum field theory states that particles with half-integer spin are fermions and those with integer spin are bosons. We discussed this in Section~\ref{BosEin1} in the preceding chapter.

   \medskip 
    
      Now something like a miracle happens that relates  the geometry  of the  Euclidean  3-space,  via the spin group,  to the geometry of the Minkowski space of relativity theory and the Lorentz group.  One can in fact show that the complexified Lie algebra $so(1,3)_{\mathbb{C}} $ of the Lorentz group $O (1, 3)$ decomposes as the direct sum of two copies of the complex Lie algebra  $ su(2)_{\mathbb{C}}$:
   $$  so(1,3)_{\mathbb{C}} = su(2)_{\mathbb{C}} \oplus su(2)_{\mathbb{C}}.$$
  It thus follows that complex finite-dimensional irreducible representations of the Lie algebra $so(1,3)$  are labeled by pairs of half-integers $(m, n)$.  The  Dirac spinor space $\mathbb{C}^4$  is a direct sum of the representations 
  $(1/2, 0)$ (left-handed Weyl spinors) and $(0, 1/2)$ (right-handed Weyl spinors)  and hence is reducible.

  \medskip

The Dirac equation 
$$( i \gamma^{\mu}\partial_{\mu} -m)\psi =0$$
is a first-order  relativistically  invariant wave equation to describe the wave function $\psi$ of a charged particle of mass $m$,  like an electron, in quantum   mechanics. It was first introduced by Dirac in his paper {\it The Quantum Theory of the Electron}    in 1928\endnote{Dirac, P. A. M.
``The Quantum Theory of the Electron."
Proceedings of the Royal Society of London. Series A,  Vol. 117, No. 778 (1928), pp. 610-624.}.  As said before, here of course we are working in natural units where $\hbar =c=1$.

\medskip 

\begin{figure}[H]
\begin{center}
\includegraphics[scale=0.6]{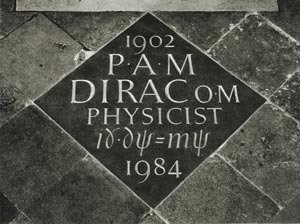}
\end{center}
\caption{The Dirac equation as it appears on his memorial stone in Westminster Abbey in London. }
\end{figure}

The Dirac equation  should be modified if we invoke the {\it principle of local  gauge invariance}. This follows  a standard procedure  replacing  partial derivatives with {\it covariant derivatives}, to include an electromagnetic field 
$A= A_{\mu}dx^{\mu}$  interacting with the  charged particle.  Let us see how this works. The {\it free Dirac equation} for a spin-\( \tfrac{1}{2} \) particle
\begin{equation*}
    (i\gamma^\mu \partial_\mu - m)\psi = 0
\end{equation*}
 is in fact invariant under  {\it global} \( U(1) \) phase transformations:
\begin{equation*}
    \psi(x) \mapsto e^{i\alpha}\psi(x),
\end{equation*}
where \( \alpha \in \mathbb{R} \) is a constant.
However, if we promote \( \alpha \) to a spacetime-dependent function \( \alpha = \alpha(x) \) and apply a {\it local} gauge transformation:
\begin{equation*}
    \psi(x) \mapsto e^{i\alpha(x)}\psi(x),
\end{equation*}
then the derivative term transforms as:
\begin{equation*}
    \partial_\mu \psi(x) \mapsto e^{i\alpha(x)}\left[\partial_\mu + i(\partial_\mu \alpha(x))\right]\psi(x),
\end{equation*}
introducing an extra term \( i(\partial_\mu \alpha(x)) \psi(x) \) which breaks the invariance.
To restore invariance, we introduce a {\it gauge field} \( A_\mu(x) \) and replace the ordinary derivative with the  {\it covariant derivative}:
\begin{equation*}
    D_\mu = \partial_\mu + ie A_\mu(x),
\end{equation*}
where the gauge field transforms under a local \( U(1) \) gauge transformation as:
\begin{equation*}
    A_\mu(x) \mapsto A_\mu(x) - \frac{1}{e}\partial_\mu \alpha(x).
\end{equation*}
The {\it minimally coupled Dirac equation},
\begin{equation*}
    (i\gamma^\mu D_\mu - m)\psi = 0,
\end{equation*}
is now {\it invariant} under local \( U(1) \) gauge transformations.
This construction illustrates the necessity of introducing a gauge field to preserve local symmetry,  which is a cornerstone of {\it gauge theory} in quantum field theory. The lesson is clear here. The local gauge invariance shows that the electron (and any matter field for that matter) cannot exist purely on its own and it should always be accompanied by a corresponding gauge boson. This gauge boson is the electromagnetic field in the case of electrons.

\medskip

  \medskip

As we said earlier, the Clifford algebra relations  for gamma matrices,  equation \eqref{Clifford}, have  many representations.  Apart from the original Dirac representation discussed above, we have the Weyl, or {\it chiral},  representation, which makes chirality manifest and is often used in quantum field theory and the Standard Model. In this representation, the matrix \(\gamma^5=i\gamma^0\gamma^1\gamma^2\gamma^3\) is diagonal and the gamma matrices are:

\[
\gamma^0 = 
\begin{pmatrix}
0  & I \\
I  & 0
\end{pmatrix}, \quad
\gamma^i = 
\begin{pmatrix}
0 & \sigma^i \\
- \sigma^i & 0
\end{pmatrix}, \quad
\gamma^5 = 
\begin{pmatrix}
- I & 0 \\
0 & I 
\end{pmatrix},
\]
where \(\sigma^i\) are the Pauli matrices and $I$  is the \(2 \times 2\) identity matrix. In this basis, a Dirac spinor \(\psi\) is written as:
\[
\psi = 
\begin{pmatrix}
\psi_L \\
\psi_R
\end{pmatrix}
\]
where \(\psi_L\) and \(\psi_R\) are two-component Weyl spinors of definite chirality. For $m=0$ the Dirac equation decomposes as the direct sum of two simpler equations for massless,  right-handed and left-handed   Weyl fermions:
$$ \sigma^{\mu}\partial_{\mu} \psi_R  =0, \quad \quad  \bar{\sigma}^{\mu}\partial_{\mu} \psi_L  =0.$$
Here $\sigma^\mu=(I,\sigma^i)$ and $\bar{\sigma}^\mu=(I,-\sigma^i)$.

\medskip

Now what does the relativistic invariance of the Dirac equation mean? The point is that the Lorentz group acts  on the Minkowski spacetime $\mathbb{R}^4$,  on gamma matrices as a 4-vector $(\gamma^0, \gamma^1, \gamma^2, \gamma^3)$,  and on vector potentials $A= A_{\mu}dx^{\mu}$ as a 1-form (covector), while on the space of Dirac spinors $\mathbb{C}^4$ it is the double cover of the Lorentz group that acts, each $L$ lifting to two matrices $\pm S(L)$ with $S(L)^{-1}\gamma^\mu S(L)=L^\mu{}_\nu\gamma^\nu$. One checks that for any Lorentz transformation  $L$, 
  $$ [( i \gamma^{\mu} D_{\mu} -m)\psi]^L =   (i \gamma^{\mu} D_{\mu}^L -m)\psi^L,$$
  where $\psi^L (x): = S(L)^{-1} \psi (Lx)$, $A^L_\mu(x):=L^\nu{}_\mu A_\nu(Lx)$, and $  D_{\mu}^L = \partial_{\mu} +  ie A_{\mu}^L.$ In particular, if $\psi$ satisfies the Dirac equation with potential $A_{\mu}$, then $\psi^L$ satisfies the Dirac equation with potential $ A_{\mu}^L$.

\medskip

 Finally, let us discuss  the negative-energy solutions of the  Dirac equation,  which  naturally led  to the idea of the {\it Dirac sea},  the prediction of {\it positrons}  and {\it antimatter}, and eventually to  fermionic  second quantization and quantum field theory. 
In  his original 1928 paper\endnote{  
P.~A.~M.~Dirac, ``The Quantum Theory of the Electron,'' Proc. Roy. Soc. A \textbf{117} (1928), 610-624.
Dirac did \emph{not} write the equation in the above-mentioned  and now standard covariant form involving the gamma matrices \( \gamma^\mu \). Instead, he introduced four \( 4 \times 4 \) matrices \( \alpha^i \) (with \( i = 1,2,3 \)) and \( \beta \), and wrote the equation in \emph{Hamiltonian form} as follows:
\[
i\hbar \frac{\partial \psi}{\partial t} = \left( -i\hbar c \, \boldsymbol{\alpha} \cdot \nabla + \beta mc^2 \right) \psi.
\]
Here,
\begin{itemize}
  \item \( \boldsymbol{\alpha} = (\alpha^1, \alpha^2, \alpha^3) \) are \( 4 \times 4 \) Hermitian matrices satisfying certain anticommutation relations,
  \item \( \beta \) is another \( 4 \times 4 \) Hermitian matrix,
  \item \( \psi \) is a four-component spinor (a column vector),
  \item \( \nabla \) is the gradient operator.
\end{itemize}
Dirac’s breakthrough was to find matrices \( \alpha^i \) and \( \beta \) such that when you square the operator on the right-hand side, you recover the relativistic energy-momentum relation:
\[
E^2 = p^2 c^2 + m^2 c^4.
\]
This equation was his path to unifying quantum mechanics with special relativity and explaining the electron’s intrinsic spin.
To express the Dirac equation in a manifestly covariant form, later authors combined the matrices \( \boldsymbol{\alpha} \) and \( \beta \) into a set of four matrices \( \gamma^\mu \) (\( \mu = 0,1,2,3 \)) defined by:
\[
\gamma^0 = \beta, \quad \gamma^i = \beta \alpha^i \quad \text{for } i = 1,2,3.
\]
These matrices satisfy the anticommutation relations of the Clifford algebra:
\[
\{ \gamma^\mu, \gamma^\nu \} = \gamma^\mu \gamma^\nu + \gamma^\nu \gamma^\mu = 2 \eta^{\mu\nu} \, \mathbb{I}_4,
\]
where \( \eta^{\mu\nu} \) is the Minkowski metric with signature \( (+,-,-,-) \), and \( \mathbb{I}_4 \) is the \( 4 \times 4 \) identity matrix.
Using these definitions, the Dirac equation can be written in the covariant form:
\[
\left( i\hbar \gamma^\mu \partial_\mu - mc \right) \psi = 0,
\]
which makes explicit the Lorentz invariance of the equation. In this form, space and time derivatives appear symmetrically, and the theory is naturally embedded into the framework of relativistic quantum field theory.}   Dirac had succeeded, by his equation 
 \[
\left( i\hbar \gamma^\mu \partial_\mu - mc \right) \psi = 0,
\]
 in unifying quantum mechanics with special relativity in a linear, first-order differential equation. This equation naturally incorporated the intrinsic spin of the electron and predicted its magnetic moment with astonishing accuracy. But it also brought with it a deeply unsettling feature: its spectrum included not only positive-energy solutions corresponding to observable electrons, but also an unbounded continuum of negative-energy states. For more than a year, this contradiction, threatening the very stability of matter, hung over the theory.

\medskip 
In the 1931 second edition of his {\it Gruppentheorie und Quantenmechanik}, before Dirac's own change in thinking,  Hermann Weyl rigorously analyzed the mathematical structure of the Dirac equation. He pointed out that the equation exhibited a fundamental symmetry, known as charge conjugation, a name that came later (Kramers, 1937). Based on this symmetry, he concluded that the negative-energy solutions must correspond to a particle with the exact same mass as the electron but with the opposite charge. Weyl did not propose a physical mechanism for this, but his mathematical insight was clear and correct.

\medskip

In an extraordinary leap of imagination, Dirac proposed that all the negative-energy levels were already filled in the vacuum. Invoking the Pauli exclusion principle, he argued that no electron could decay into these occupied states. A “hole” in this sea of negative energy, i.e., the absence of an electron,  would behave like a particle of opposite charge: thus emerged the prediction of the positron, before its experimental detection. By postulating an invisible sea of unobservable particles to save the consistency of the theory, Dirac redefined the very concept of vacuum, taking quantum mechanics into a profoundly new conceptual domain and laying the groundwork for quantum field theory.

\begin{figure}[H]
\begin{center}
\includegraphics[scale=0.7]{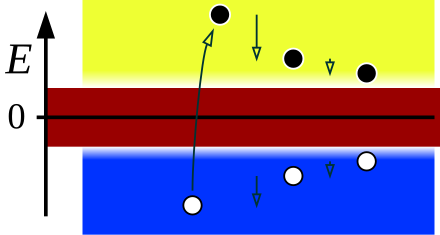}
\end{center}
\caption{Dirac sea for massive particles (black)  and antiparticles (white) (Wikipedia).}
\end{figure}

Dirac’s proposal of a “sea” of negative-energy electrons to explain the vacuum met with considerable skepticism when it was first introduced. Niels Bohr and Wolfgang Pauli were openly critical: they objected to the notion of an infinite charge density permeating space, which seemed to contradict both electrodynamics and physical intuition. Pauli in particular was uneasy with the idea of an invisible medium whose only function was to block decay into negative-energy levels, since it felt to him like an artificial fix.  Weyl showed that a hole in the Dirac sea must have the mass of the electron, so that it could not be the proton (as Dirac initially hoped): the proton is nearly 2000 times heavier than the electron. Oppenheimer (with Tamm) showed that if holes were protons, hydrogen atoms would annihilate quickly. This was a severe blow to Dirac’s identification, but it left open the possibility of a new particle: a positively charged counterpart to the electron with the same mass.
Moreover, they worried that such a picture lacked a clear experimental signature and raised difficult questions about the infinite background energy and charge. Despite these objections, Dirac’s idea later found an unexpected reinterpretation in quantum field theory, where the “sea” became a metaphor for the filled negative-energy states of the Dirac vacuum and a precursor to the concept of the quantum vacuum teeming with virtual particles.

\medskip 

Dirac’s resolve was remarkable. In the face of criticism, he refined his interpretation. By 1931, he had stopped identifying the hole with the proton and instead proposed it as a new particle,  an ``anti-electron.” He did not yet use the word “positron,” but he had effectively predicted its existence.
Dirac’s bold hypothesis was spectacularly confirmed in 1932 when Carl Anderson, while studying cosmic rays in a cloud chamber, discovered the positron. Anderson’s experimental photographs showed tracks corresponding to particles of positive charge with a mass comparable to the electron's. This vindicated Dirac’s theory and ushered in the modern concept of antimatter.

\medskip 

The conceptual leap Dirac made in imagining the vacuum as a filled sea, and the idea that a hole in this sea could behave as a real, observable particle, remains one of the most daring and imaginative proposals in theoretical physics, all the more remarkable given that it preceded any experimental hint of such a particle\endnote{The key papers tracing the history of this fundamental discovery are the following:
\begin{enumerate}
    \item P.~A.~M.~Dirac, ``The Quantum Theory of the Electron,'' \emph{Proc. Roy. Soc. A} \textbf{117} (1928), 610-624.
    \item P.~A.~M.~Dirac, ``A Theory of Electrons and Protons,'' \emph{Proc. Roy. Soc. A} \textbf{126} (1930), 360-365.
    \item P.~A.~M.~Dirac, ``Quantised Singularities in the Electromagnetic Field,'' \emph{Proc. Roy. Soc. A} \textbf{133} (1931), 60-72.
    \item C.~D.~Anderson, ``The Positive Electron,'' \emph{Phys. Rev.} \textbf{43} (1933), 491-494.
    \item C.~D.~Anderson, ``The Apparent Existence of Easily Deflectable Positives,'' \emph{Science} \textbf{76}, No. 1967 (1932), 238-239.
\end{enumerate}}. 
Dirac's idea introduces the concept of  {\it antiparticles}  and avoids the instability of the vacuum, since electrons cannot transition into already occupied states (Pauli exclusion principle).
The process of interpreting a hole in the Dirac sea as a positron is formalized through  {\it charge conjugation}, which transforms a particle into its antiparticle. Mathematically, in the Dirac or Weyl basis, charge conjugation is defined as:
$$\psi^C (x) = \gamma^5 K \psi(x)^*,$$
where $K= \gamma^0 \gamma^1 \gamma^3,$
 \( \psi^*(x) \) is the complex conjugate of the spinor \( \psi(x) \), and \( C \) is the charge conjugation operator. The action of \( C \) transforms an electron into a positron, or, more generally, it reverses the charge of any fermion. As explained above, the prediction of the positron and antimatter in general looked highly   speculative before Carl Anderson's discovery of the positron among cosmic rays in a cloud chamber.  Today, positrons play a crucial role in Positron Emission Tomography (PET) scans in hospitals. PET scans use radioactive tracers emitting positrons to create detailed images of metabolic and physiological processes, aiding in the diagnosis and treatment of cancer, brain disorders, and heart conditions.

\begin{figure}[H]
\begin{center}
\includegraphics[scale=0.15]{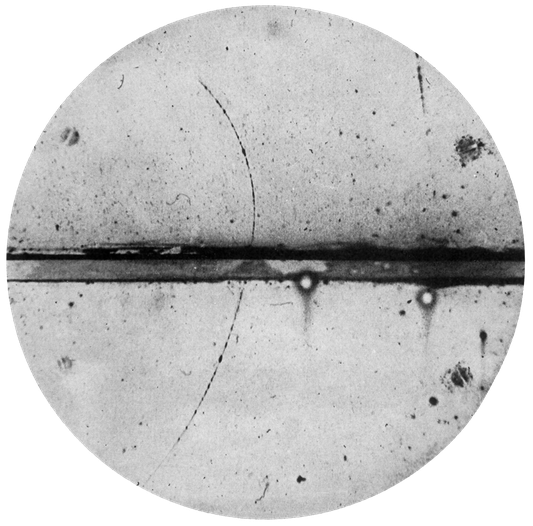}
\end{center}
\caption{A cloud chamber photograph of the first observed positron, 2 August 1932 (Wikipedia).}
\end{figure}

\medskip 
Mathematically speaking,  when you start with a real vector space, and you take the corresponding Clifford algebra, and you look for spinors,  for the spin representation,  it happens that if the vector space happens to be a complex vector space, then there is a canonically associated spin representation. That's a fact. Now,  what does happen in the case of the Dirac sea? What happens is that you start with the Hilbert space associated to the Dirac equation. Now this Hilbert space has a given complex structure, which is a standard one. And if you take the spin representation of this complex structure, it does not work. It would give you an infinite-dimensional representation of the Clifford algebra, but the energy would fail to be positive there. So what do you do? You take the phase of the Dirac operator. In other words, you take the operator which is giving you the sign of the eigenvalues, which is $+1$ for positive spectrum and $-1$ for negative spectrum. And now you replace the complex multiplication by $i$  by its product by this operator. So you replace $i$  by $i$  times $F$, where $F$ is this sign  operator. And what happens when you do that is that if you do the computation, you will find out that now the representation associated to this complex structure and hence the corresponding spinors have positive energy and everything works. And this is the abstract meaning of saying that the vacuum has been filled up with ``junk.''

\medskip

The Dirac sea  was a precursor to the full development of   quantum field theory (QFT) through  the method of second quantization  in Fock space. The algebraic relations between the annihilation and creation operators are governed by an infinite-dimensional Clifford algebra and allow one to formally write down the Hamiltonian  for a fermionic field in QFT as:
\[
 H = \sum_p E_p \left( a_p^* a_p + b_p^* b_p \right),
\]
where:
\begin{itemize}
    \item \( a_p^* \) and \( a_p \) are the creation and annihilation operators for particles (electrons),
    \item \( b_p^* \) and \( b_p \) are the creation and annihilation operators for antiparticles (positrons),
    \item \( E_p \) is the energy of the particle with momentum \( p \).
\end{itemize}
The role of the Dirac sea in this formulation appears simply as the subtle choice of the spin representation of this infinite-dimensional Clifford algebra, a choice whose effect is to restore the positivity of energy. This emphasizes the key distinction between the algebra and its representation in Hilbert space, and replaces 
 the concept of the Dirac sea by the second quantization formalism. The Dirac sea thus provided the first theoretical explanation for the existence of  antiparticles  and laid the groundwork for the full development of  quantum electrodynamics.

 \newpage
\theendnotes
\setcounter{endnote}{0}

\chapter{Ode to the square root}\label{chapterode}
\label{Ode}

\section{Geometry and topology of the Dirac operator}
\label{GTDirac}
\begin{quote}
{\it Atiyah: Why is the $\hat{A}$-genus an integer for spin manifolds?\\
Singer: What’s up, Michael? You know the answer much better than I.\\
Atiyah: There’s a deeper reason…\endnote{This exchange  between M. F. Atiyah and I. M. Singer happened in Oxford in 1962 and formed the foundation of their celebrated work on the index theorem. For details see: \textit{The Founders of Index Theory}, S.-T. Yau (ed.), International Press of Boston (2003).}}
\end{quote}

It is a remarkable   fact that one of the most  important equations of quantum mechanics and quantum field theory, the Dirac equation, turns out to play an equally important role in the geometry and topology of  manifolds and their  modern incarnations in noncommutative geometry. 
Why is it so? Is there an explanation that runs  deeper than just a technical formulation of ideas which tend to bury  things  under  a mass of  detail?  How can we understand  the deeper reason for this connection between manifold geometry and topology on the one hand  and quantum physics on the other? 

\medskip

 In the Riemannian setting, the Dirac operator is a first-order elliptic differential operator. Its ellipticity, as shown  by the Atiyah-Singer index theorem, is the key to its profound applications in geometry and topology. Being first order is crucial: it allows all 
$K$-homology classes of a spin manifold to be realized by twisting the Dirac operator with vector bundles. In contrast, second-order operators like the Laplacian, while encoding important geometric data such as volume and scalar curvature through their spectrum, fall short in capturing the full topological content of the manifold. As we shall see later in this book, spectral geometry shows that the Dirac operator also retains geometric information, such as volume and scalar curvature,  within its spectrum. This dual capacity to encode both topological and geometric data explains why the Dirac operator, rather than the Laplacian, plays such a central role in the study of manifolds, both in classical differential geometry and in the framework of noncommutative geometry. 

\medskip

Algebraically, and somewhat loosely, the Dirac operator can be viewed as a sophisticated ``square root" of the Laplacian. This idea of extracting square roots, not just numerically but in a structural and conceptual sense, opens a rich mathematical landscape. In fact, the art of constructing new, deeper objects by taking ``square roots" of existing ones, such as passing from the Laplacian to the Dirac operator, is the unifying theme of this chapter. It reflects a broader philosophical move: revealing hidden symmetries, finer structures, or richer algebraic frameworks that remain inaccessible at the level of the original concepts.

\medskip

What are  the  mathematical underpinnings  of the Dirac equation \eqref{DiracE}? As  equation \eqref{Laplaceroot} indicates,  one of  its main features  is that the operator---let us call it  the {\it Dirac operator}--- 
$$D =  i \gamma^{\mu}\partial_{\mu} $$ 
  is 
  {\it first order}   and is a   {\it square root}  of a Laplace-type operator, i.e.,  minus the d'Alembertian: 
  $$ D^2 = -\left(\partial_0^2 -  \partial_1^2- \partial_2^2 - \partial_3^2\right).$$
  In  view of the eventual applications we have in mind, we switch now to a positive-definite metric as opposed to Dirac's original Minkowski metric and work over $\mathbb{R}^n$ instead of $\mathbb{R}^4$. It is also important to work with general spinors now.  So  the {\it spinor field} 
  $$\psi: \mathbb{R}^n \to S$$ 
  should take values in a linear space $S$ on which ``gamma  matrices'' act. What does this mean? There is indeed   a very general mathematical setting of  {\it Clifford algebras}   and their linear representations that capture this idea  very well.  Clifford algebras, the grand castle in which the 
souls of gamma matrices, pure and abstract,  live,   were first defined by a British mathematician, William Kingdon Clifford, in a paper\footnote{W. K. Clifford,  {\it Applications of Grassmann's extensive algebra.} Am. J. Math.,
1:350,
1878.} published in 1878, long before Pauli  or Dirac introduced their celebrated  spin matrices or gamma matrices.  Let us explain all this first before getting to the Dirac operator itself.

  \medskip 
  
   Clifford algebras are intimately tied to the geometry of a vector space  equipped with a symmetric bilinear  form. Concretely,   let $(V, B)$ be a finite-dimensional  vector space equipped with a symmetric bilinear form $B$. Its {\it Clifford algebra} 
$\mathrm{Cl}(V, B)$ is the universal algebra generated by vectors in $V$ subject to the relations
$$ x  y + yx  =  - 2 B(x, y)$$
for all $x, y  \in V$.

\medskip 

To be concrete,  from now on let us assume that  $V$ is a real vector space and $B$ is positive definite. Then   any unit vector $x$ as an 
element of the Clifford algebra satisfies 
$$ x^2= -1, $$
 i.e., $x$  is a square root of $-1$.  Thus when $V$ has dimension one, its  Clifford algebra is just the  complex numbers. When the dimension of $V$ is bigger than one,  the Clifford algebra is noncommutative and $-1$ will have infinitely many square roots in the algebra. For example, when $V$ is two dimensional, we recover Hamilton's quaternion algebra  $\H$. 

\medskip 

Let $S$ be a {\it Clifford module},  that is, a vector space on which the Clifford algebra $\text{Cl}(V) $ acts as an algebra, and let $C^{\infty} (V, S)$ denote the space of smooth $S$-valued functions on $V$.  The Dirac operator 
$$ D: C^{\infty} (V, S) \to C^{\infty}(V, S)$$ 
is now defined as 
$$ D \psi =  e^{\mu} \partial_{\mu} \psi,$$
where $e_{\mu}$ is an orthonormal basis for $(V, B)$ and we have used the Clifford action on $S$. 
This may look a bit too abstract compared to Dirac's original definition of his operator, but as we shall see soon,  it is a necessary intermediate step to define Dirac operators on spin Riemannian manifolds. 

\medskip 

In any case let us fix an orthonormal basis $e_1, \dots, e_n$ for $V$. Then,    using the Clifford algebra relations for ${e_{\mu}}$  
$$ e_{\mu} e_{\nu}  + e_{\nu} e_{\mu} = - 2 \delta_{\mu \nu},$$
we see that the Dirac operator  
$D$ is in fact a square root of the Laplacian $ \Delta$:
$$ D^2 = \Delta,$$
where 
$$ \Delta = - \sum \partial_i^2.$$

\medskip

   It is interesting to note   that Hamilton, already in 1846,  had thought about the square root of the Laplacian of flat 3-space using his newly found quaternions  and wrote the equation 
   $$\nabla^2 =  \Delta,$$
   where 
   $$  \nabla = i \partial_x + j\partial_y + k\partial_z$$
   acts on   quaternion-valued  functions 
   $$\psi: \mathbb{R}^3 \to \mathbb{H}.$$  This operator was rediscovered by Pauli in the 1920s in his two-component spinor formalism as 
   $$  i\sigma_x \partial_x + i\sigma_y \partial_y +  i\sigma_z \partial_z$$
   acting on non-relativistic electron wave functions $\psi: \mathbb{R}^3 \to \mathbb{C}^2.$ All of this of course had a precursor in dimension 2. Then the simplest choice for $S$ is $\mathbb{C}^2$, while  the Dirac operator reduces to 
   $$ D= i\sigma_x \partial_x + i\sigma_y \partial_y  =  2i \left( \begin{matrix}
0 & \partial_{z} \\
\partial_{\bar{z}} & 0
\end{matrix}\right).$$
Here $\partial_{\bar{z}}= \frac{1}{2}( \partial _x + i\partial_y)$ is the Cauchy-Riemann operator of complex analysis.

\medskip

Let \( \mathbb{R}^n \) be the flat Euclidean space and let \( A= A_\mu \, dx^\mu \) be a gauge potential taking values in the Lie algebra of a matrix Lie group (e.g.,  $U(N)$ or  $GL(N)$). Thus $A$ is simply a Lie-algebra-valued 1-form.  The Dirac operator minimally coupled to this gauge field is defined by
\[
D_A = e_\mu (\partial_\mu + A_\mu),
\]
where the \( e_\mu \) act by Clifford multiplication and satisfy the Clifford algebra relation
\[
e_\mu e_\nu + e_\nu e_\mu = -2 \delta_{\mu\nu}.
\]

The square of the Dirac operator \( D_A^2 \) then takes the form:
\[
D_A^2 =   -(\partial_\mu + A_\mu)(\partial_\mu + A_\mu) + \frac{1}{2} e_\mu e_\nu F_{\mu\nu},
\]
where \( F_{\mu\nu} \) is the curvature (field strength) associated with the connection \( A \), given by
\[
F_{\mu\nu} = \partial_\mu A_\nu - \partial_\nu A_\mu + [A_\mu, A_\nu].
\]
In the above expression for $D_A^2$, 
    the first term is the \emph{gauge-covariant Laplacian}, acting on spinor-valued sections, and 
    the second term encodes the interaction between spinors and the gauge field, via Clifford multiplication.
     This identity is a special case of the \emph{Weitzenböck formula} in flat space.

\medskip

         A natural question,   motivated by  a desire to unify  Dirac's theory of the electron  and Einstein's general theory of relativity,  was how to formulate a theory of spinors on Lorentzian manifolds and a Dirac equation for  them.  Let us look at this question  in the context of  Riemannian manifolds. The problem is then
to relate the representation theory of the spin group to the tangent bundle or frame bundle of an oriented Riemannian manifold.  Since there is no well-defined relationship as such,   the problem seemed to be out of reach. In fact the great French geometer \'Elie Cartan ends his beautiful book, {\it The Theory of Spinors}  (1938),  by proving a theorem on  the very last page showing that within the  formalism of differential geometry of his time, that is, within the classical tensor calculus in coordinates, it is impossible to formulate a theory of spinors and a Dirac equation:

  \vskip 0.5cm

    \begin{quotation}

   \noindent  {\it ``THEOREM. With the geometric sense we have given to the word `spinor' it is
impossible to introduce fields of spinors into the classical Riemannian
technique; that is, having chosen an arbitrary system of co-ordinates $x^i$
for the space, it is impossible to represent a spinor by any finite number
$N$ whatsoever, of components $u_{\alpha}$ such that  the $u_{\alpha}$  have covariant derivatives
of the form
$$ u_{\alpha, i}= \frac{\partial u_{\alpha}}{\partial x^i} + \Lambda^{\beta}_{\alpha i} u_{\beta},$$
where the $\Lambda^{\beta}_{\alpha i}$ are determinate functions of $x^h$.''}

\end{quotation}

  What \'{E}lie Cartan noticed was that while tensor fields are naturally attached to a manifold through its tangent bundle,  spinor fields  need an extra structure, which came to be called a   {\it spin structure} on a manifold. This was, however, almost beyond the methods available at the  time, within the classical tensor calculus in coordinates.  A {\it spin structure} is a refinement of both a Riemannian metric and an orientation on the manifold. It is a kind of square root of both.
It may not exist, and when it exists,  it may not be unique. 
And here lie  the many mysteries surrounding  spinors and the Dirac operator that were  eventually explained  by mathematicians Michael Atiyah and Isadore Singer
in the course of the  discovery of their  celebrated index theorem.

\medskip

\begin{figure}[H]
\begin{center}
\includegraphics[height=180bp]{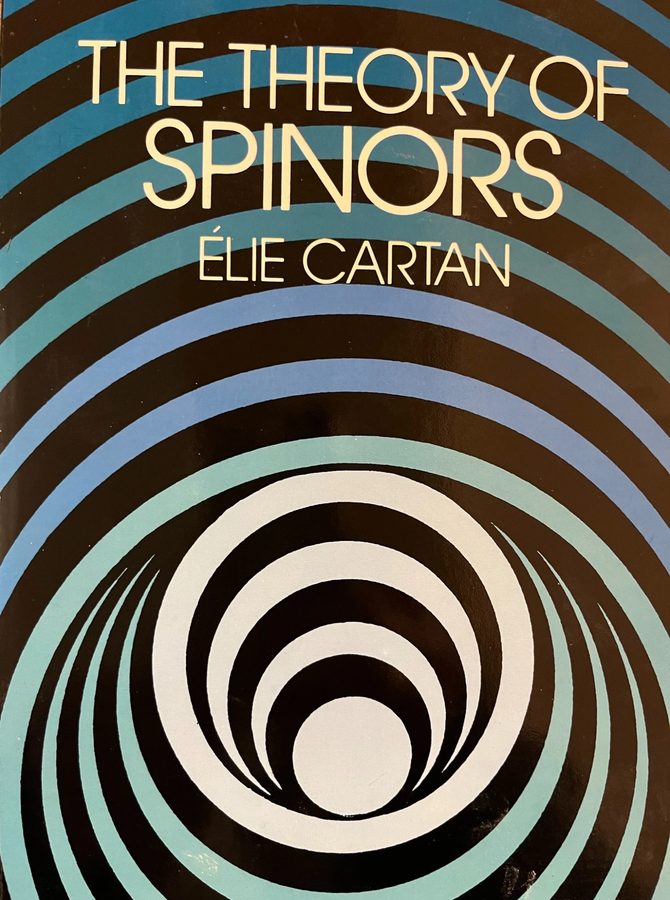}
\end{center}
\caption{\'{E}lie Cartan's book on the theory of spinors first appeared in French in 1938. Photograph of the authors' copy of the English edition.}
\end{figure}

Let us recall the question   they were trying to answer: why is the $\hat{A}$-genus of a spin manifold an integer? Rokhlin's theorem is one of the consequences of their answer.   In 1952, the Russian mathematician Vladimir Rokhlin proved that the signature $\sigma(M)$ of a smooth, closed, spin 4-dimensional manifold is divisible by 16. While divisibility by 8 was already known (it holds for every even unimodular form),  the appearance of 16 was surprising and called for a deeper explanation.  Atiyah and Singer  showed that for a spin manifold, the $\hat{A}$-genus coincides with the index of the Dirac operator and that this index is  even in dimensions  4 mod 8.  
For a 4-dimensional manifold, the Hirzebruch signature theorem shows that the signature is  $-8$ times the $\hat{A}$-genus, so  this implies Rokhlin's theorem.
 It thus became clear that the Dirac operator, when suitably defined on a spin manifold, combined with the index theorem, provides the missing analytic explanation for the divisibility by 16 in Rokhlin's theorem.

\medskip

So now let us define the Dirac operator of a spin manifold. Let $(M, g)$ be a     smooth $n$-dimensional oriented Riemannian manifold with metric $g$. The Dirac operator  is a first-order elliptic differential operator that generalizes the classical Dirac operator  to the setting of spin geometry. Its definition requires the manifold to be equipped with a \textit{spin structure}.
A spin structure on $(M, g)$ exists if and only if the second Stiefel-Whitney class $w_2(M) \in H^2(M, \mathbb{Z}_2)$ vanishes.  Assuming $M$ is spin, there exists a principal $\mathrm{Spin}(n)$-bundle $P_{\mathrm{Spin}}$ that lifts the oriented orthonormal frame bundle $P_{\mathrm{SO}(n)}$ under the double cover $\mathrm{Spin}(n) \to \mathrm{SO}(n)$.
The \textit{spin bundle} $\mathbb{S}$ is associated to $P_{\mathrm{Spin}}$ via the spin representation $\rho: \mathrm{Spin}(n) \to \mathrm{End}(S)$.   It  is a vector bundle of rank $2^{\lfloor n/2 \rfloor}$.
The Clifford algebra bundle $\mathrm{Cl}(TM)$ is a bundle of algebras  whose fiber at a point $x\in M$ is the Clifford algebra generated by  the tangent space at $x$, $T_x M$. To define the Clifford algebra  bundle, we don't need a spin structure on $M$. The spin bundle is in a sense the square root of the Clifford algebra bundle.  
Sections of the spin  bundle are called \textit{spinors}, and the Clifford action of a tangent vector $X \in TM$ on a spinor $\psi \in \Gamma(\mathbb{S})$ is denoted $X \cdot \psi$.

\medskip 
The Levi-Civita connection $\nabla^g$ on $TM$ lifts to a connection $\nabla^\mathbb{S}$ on $\mathbb{S}$, preserving the Clifford structure:
\[
\nabla^\mathbb{S}(X \cdot \psi) = (\nabla^g X) \cdot \psi + X \cdot \nabla^\mathbb{S}\psi.
\]
Finally the  {\it Dirac operator} $D$ is defined as the composition of the covariant derivative $\nabla^\mathbb{S}$ with Clifford multiplication:
\[
D\psi = \sum_{i=1}^n e_i \cdot \nabla^\mathbb{S}_{e_i}\psi,
\]
where $\{e_i\}_{i=1}^n$ is a (local)  orthonormal frame of $TM$, and $e_i \cdot$ denotes Clifford multiplication. Let us list some of the crucial properties of the Dirac operator:

\begin{itemize}
    \item {\it Ellipticity}: The Dirac operator is elliptic, as its principal symbol is invertible.
    \item {\it Lichnerowicz formula}: The square of the Dirac operator relates to the spin Laplacian and the scalar curvature of $M$:
    \[
    D^2 = \nabla^{\mathbb{S}*} \nabla^\mathbb{S} + \frac{\kappa}{4},
    \]
    where $\kappa$ is the scalar curvature of $M$.
    \item {\it Index theorem}: On compact even-dimensional spin manifolds, the spin bundle decomposes as $\mathbb{S} =\mathbb{S}^+ \oplus \mathbb{S}^{-},$ and $D: \Gamma(\mathbb{S}^+) \to \Gamma(\mathbb{S}^-).$
The index of $D$ is related to the topology of $M$ via the {\it Atiyah-Singer index theorem}:
    \[
    \mathrm{index}(D)= \int_M \hat{A}(M),
    \]
    where $\hat{A}(M)$ is the $\hat{A}$-class of $M$, and $\mathrm{index}(D) = \mathrm{dim \,  ker}(D) - \mathrm{dim \, ker}(D^*)$.
\end{itemize}
The $\hat{A}$-class of a \( 4k \)-dimensional oriented manifold is defined by the formal power series:
\[
\hat{A}(M) = \prod_{i=1}^{k} \frac{x_i/2}{\sinh(x_i/2)},
\]
where the \( x_i \) are formal variables with
\[
p_i(M) = \sigma_i(x_1^2, \dots, x_k^2),
\]
where \( \sigma_i \) are the elementary symmetric polynomials, and $p_i(M)$ are the Pontryagin classes of $M$. 
Expanding this expression in terms of  {\it Pontryagin classes}, we obtain:
\[
\hat{A}(M) = 1 - \frac{1}{24} p_1 + \frac{1}{5760} (-4 p_2 + 7 p_1^2) + \frac{1}{967680} (-16 p_3 + 44 p_1 p_2 - 31 p_1^3)+\dots.
\]
The $\hat{A}$-genus is closely related to the Hirzebruch $L$-class, the characteristic class whose evaluation on the fundamental class of a smooth oriented manifold gives the signature via the Hirzebruch 
signature theorem.\endnote{See:  Friedrich Hirzebruch, \textit{Topological Methods in Algebraic Geometry},
3rd enlarged edition,
Springer-Verlag,
1966.}

\section{Ode to the square root}

\begin{quotation}
\noindent {\it ``Take Hamilton's quaternions: the physicists threw away most of this very powerful mathematical system, and kept only the part---the mathematically almost trivial part---that became vector analysis. But when the whole power of quaternions was needed, for quantum mechanics, Pauli reinvented the system on the spot in a new form. Now, you can look back and say that Pauli's spin matrices and operators were nothing but Hamilton's quaternions\dots''} \\
 ---Richard Feynman\endnote{Richard  Feynman (1999), {\it The Pleasure of Finding Things Out}. Cambridge, Mass.: Perseus Publishing.}
\end{quotation}

Square roots of mathematical entities, and not just numbers,   have played a major role in advancing mathematics and expanding its horizons. 
A key idea here is that square roots are more fundamental, although they are less accessible and harder to imagine.  The process of finding square roots has always been challenging, yet it is consistently rewarding and full of surprises. Consider, for instance, the profound discovery by the Pythagoreans that the diagonal of a unit square is not a rational number, necessitating the invention of a new class of numbers, called {\it irrational numbers},  to account for all such quantities. 
Similarly, the development of a number system  in Renaissance Italy that legitimizes \( \sqrt{-1} \) marked a significant leap forward in mathematical understanding of polynomial equations and their roots, a step that eventually led to Galois theory. 
Complex numbers, quaternions, Clifford algebras, spinors, and Dirac operators were all discovered when  mathematicians   and physicists tried to find (or should we say invent?)  square roots of quantities like  negative numbers, vectors, or differential operators. This process  is full of confusion and   mystery, and  is  never without a certain mystical charm!  
When we  compare  the words {\it irrational, imaginary,} or  {\it  transcendental}   with  the words {\it rational, real} or    {\it algebraic},  we start to grasp  the sense of confusion and   frustration  of mathematicians of earlier times  when  they confronted new types of  numbers for the first time. The progress was always slow and arduous.  

\medskip 

 For example, let us take the case of complex numbers. The popular belief is  that complex  numbers and  especially 
the imaginary unit
$$ i= \sqrt{-1}$$
were introduced to give a meaning  to  solutions 
$$ {\displaystyle x={\frac {-b\pm {\sqrt {b^{2}-4ac}}}{2a}}\ \ }$$
of a quadratic equation $ax^2 + bx +c =0$ when its discriminant $b^2-4ac$ is negative.  This was, however, not the case at all, simply because 
   people thought: if  the equation has no real solutions, why should we bother at all? They thought it has no solutions and that is the end of the story. This was more or less the attitude of Cardano in his great work {\it Ars Magna.} So what was the reason behind the discovery, or invention,  of complex numbers? 
The answer is it 
  was    indeed the cubic equations, especially when all  their  roots are real (!),   that prompted a serious study of  complex numbers. The Italian engineer and mathematician Rafael Bombelli (1526-1572/73) was the first to note that to express the  real roots of some cubic equation by radicals,  roots of negative numbers are necessary. He gave a systematic  account of rules  for  manipulating   complex numbers in his book {\it L'Algebra}, which was published in  1572.\endnote{Roy Wagner, {\it The geometry of the unknown: Bombelli's Algebra Linearia}, in A. Heeffer and M. van Dyck (eds.), {\it Philosophical Aspects of Symbolic Reasoning in Early Modern Mathematics}, Studies in Logic 26, College Publications, London, 2010, pp. 229-269.}

\begin{quote}
{\it ``I have found another kind of cubic root which is very different from the others\dots{} It happens in the case of the chapter `Cube equals things and numbers' when the cube of one third of the things is greater than the square of one half of the number\dots{} This kind of root will seem to many more sophistic than real, and I held this opinion myself until I found its demonstration in lines."}\\
---Rafael Bombelli  in his book {\it L'Algebra}, Bologna 1572, p. 169.

\end{quote}

\begin{quotation} \noindent {\it ``Bombelli\dots{} takes care to give explicitly the rules for
calculation of complex numbers in a manner very close
to modern  expositions.''}\\
---Nicolas Bourbaki\endnote{Bourbaki, {\it \'El\'ements d'Histoire des Math\'ematiques}, quoted in La Nave and Mazur, {\it Reading Bombelli}, Mathematical Intelligencer, Volume 24, pages 12-21, (2002).} 
\end{quotation}

\medskip

Let us explain this a bit. As is well known, in the early 16th century   Italian algebraists Scipione del Ferro (1465-1526) and Niccolò Tartaglia (1500-1557) 
  discovered a formula to solve the cubic equations 
$$ x^3+px+q=0$$
by radicals. This formula was then presented in Cardano's  {\it Ars Magna} in the form, using modern notation,  
\begin{equation}  x= \sqrt[3]{-\frac{q}{2} + \sqrt{\left (\frac{q}{2} \right) ^{2} +\left (\frac{p}{3} \right) ^{3} }} + \sqrt[3]{-\frac{q}{2}  -  \sqrt{\left (\frac{q}{2}  \right) ^{2} +\left (\frac{p}{3} \right) ^{3} }}. \label{Cardano3}
\end{equation}
This is quite a remarkable formula. First of all, unlike the quadratic formula, which was known for a long time and to many civilizations,  
this was a totally new discovery.  It is not clear how del Ferro  and after him  Tartaglia arrived at this formula. This is all the more surprising if we remember that they did not have any of our modern algebraic notations and everything was expressed in words and proved using geometry! Now assume the equation has three distinct  real roots. Then $ \left (\frac{q}{2} \right) ^{2} +\left (\frac{p}{3} \right) ^{3}  < 0$, and to use Cardano's formula to express these real roots one must extract  cube roots of a complex number. But it was not clear back then that  a complex number has a third root at all. 
 It can be shown that in this case,  provided the polynomial is irreducible,  none of the roots can be expressed by  real radicals! This was indeed quite confusing,  especially since 
  Cardano's formula  \eqref{Cardano3} shows that the roots   are expressible as complex radicals. This case came to be called {\it casus irreducibilis}. 

\medskip 

\begin{figure}[H]
\begin{center}
\includegraphics[scale=1.3]{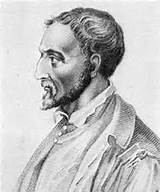}
\end{center}
\caption{Rafael Bombelli (1526-1572/73).}
\end{figure}

Bombelli, in some cases, explicitly computed the cube roots of complex numbers.  One   example appears in his treatment of the equation  
\[
x^3 = 15x + 4,
\]  
which has the three real roots \( x = 4 \), \( x = -2 + \sqrt{3} \), and \( x = -2 - \sqrt{3} \). Bombelli observed that \( (2 + i)^3 = 2 + 11i \),
and $(2-i)^3= 2-11i$,  likely through a clever guess rather than systematic computation. Using this, and applying Cardano's formula,   he obtained

\[
x = \sqrt[3]{2 + 11i} + \sqrt[3]{2 - 11i} =  (2+ i) + (2-i) =  4,
\]  
which is a valid root of the equation.
However, as mentioned earlier, the existence of cube roots of arbitrary complex numbers was far from obvious at the time. This gap was eventually bridged in the early 18th century with the advent of de Moivre’s formula. To see why a cube root extraction is not so easy without de Moivre’s formula, let us write 
\[
(a + ib)^3 = \alpha + i\beta,
\]
which leads to the equations
\begin{align*}
a^3 - 3ab^2 &= \alpha, \\
3a^2b - b^3 &= \beta.
\end{align*}
Now if we eliminate $a$ we obtain again a cubic equation for $b$:
\[
4b^3 - 3Rb + \beta = 0,
\]
where   $R = (\alpha^2 + \beta^2)^{1/3}. $  So we are back to a cubic equation again!

\medskip

A particularly striking example arises in the classical problem of angle trisection. Consider the trisection of a \(60^\circ\) angle, which amounts to constructing the real number \(x = \cos(20^\circ)\). This quantity satisfies the irreducible cubic equation with three real roots:
\[
x^3 - \frac{3}{4}x - \frac{1}{8} = 0.
\]
Applying Cardano’s formula to solve this equation yields the expression:
\[
\cos(20^\circ) = \frac{ \sqrt[3]{1 - i\sqrt{3}} + \sqrt[3]{1 + i\sqrt{3}} }{2\sqrt[3]{2}}.
\]
Although this expression involves complex radicals, the solution itself is manifestly real. Nevertheless, it can be shown that \( \cos(20^\circ) \) cannot be expressed in terms of real radicals alone. This paradoxical situation exemplifies the profound necessity of complex numbers: even when seeking real roots, the full generality of Cardano’s formula  compels us to pass through the complex domain.
Thus, complex numbers were not introduced as an abstract mathematical curiosity, but rather imposed themselves as an unavoidable extension of real numbers. To ensure the universal validity of algebraic formulas, particularly those solving cubic and quartic equations, the acceptance of complex numbers became essential.

\medskip

\begin{figure}[H]
\begin{center}
\includegraphics[scale=2]{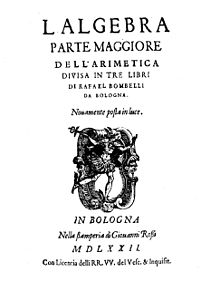}
\end{center}
\caption{A founding text of algebra: Rafael  Bombelli's {\it L'Algebra}, 1572.}
\end{figure}

\medskip

By the way, it is delightful to imagine Bombelli’s astonishment if we whispered to him across the centuries that 
\begin{center}
{\it inverse temperature  $\beta$  =  imaginary time $\tau$,}
\end{center}
to let him know that  the very numbers he once conjured from impossibility now shape the fabric of quantum mechanics and its relation 
to thermodynamics!\endnote{The slogan  ``inverse temperature = imaginary time"  arises naturally from quantum statistical mechanics. It can be justified in several ways. For example, 
in quantum mechanics, the Heisenberg time evolution of observables is given by:
\[
\alpha_t(X)=e^{itH}Xe^{-itH}.
\]
Setting time to the imaginary value $t=i\beta$, where, in units with $\hbar=1$, the inverse temperature is 
\[
 \beta = \frac{1}{kT},
\]
gives the relation 
\[
\alpha_{i\beta}(X)=e^{-\beta H}Xe^{\beta H},
\]
which gives the equality of the traces, for any other observable $Y$, of the operators 
\[ e^{-\beta H}\, Y \alpha_{i\beta}(X)\sim Y \,e^{-\beta H}\,X\sim e^{-\beta H}\,X \,Y
\]
using the invariance of the trace under cyclic permutations. One thus obtains the KMS$_\beta$
condition, which amounts to moving  to the left the term $X$ on the right in the evaluation of a state on the product $YX$ of two observables by
letting $X$ evolve at the purely imaginary time $t=i\beta$.\newline
There is a nuance of sign between this time evolution of physics and the group of modular automorphisms of the Tomita-Takesaki theory (see Chapter \ref{VNRings}). For the Gibbs state $\varphi(X)={\rm Tr}(\rho X)$, with $\rho=e^{-\beta H}/{\rm Tr}(e^{-\beta H})$, the modular automorphism group, written $\sigma_t^\varphi(X)=\Delta_\varphi^{it}X\Delta_\varphi^{-it}$ in the notation of Takesaki, is given by
\[
\sigma_t^\varphi(X)=\rho^{it}X\rho^{-it}=e^{-it\beta H}Xe^{it\beta H}=\alpha_{-\beta t}(X).
\]
Thus the modular group is the time evolution of physics run backwards, with $\beta$ as the unit of time: it is $\sigma_{-t}^\varphi$, and not $\sigma_{t}^\varphi$, which fulfills the KMS condition at $\beta=1$.
}

\begin{figure}[H]
\begin{center}
\includegraphics[scale=0.28]{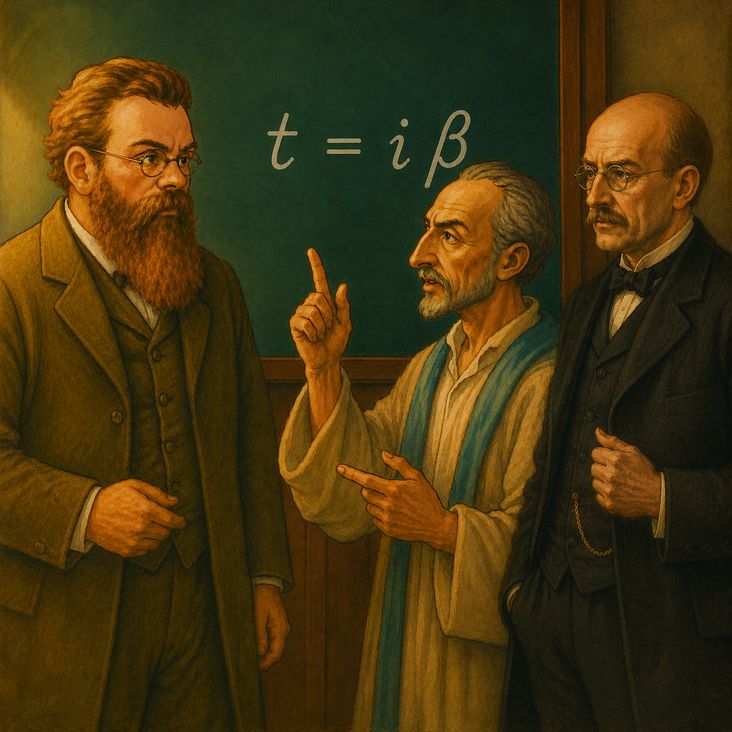}
\end{center}
\caption{Boltzmann, Bombelli, Planck: A timeless encounter in the quantum land.}
\end{figure}

\medskip 

 It took about 250  years, from the  appearance of Rafael Bombelli's great work {\it L'Algebra},   where complex    numbers were treated carefully, to  William Rowan Hamilton's modern definition of complex numbers in 1837. An important step by Argand, Wessel, and Gauss  was a geometric description of complex numbers as points in the plane. This clarified many things, but why should complex numbers be built on the axioms of Euclidean geometry? These were axioms  whose necessity   mathematicians had started to doubt. 
Hamilton (1805-1865) tried to give a solid foundation for algebra in general and complex numbers in particular, independent  of  geometry. He formulated his ideas   in his 1837 essay on  algebra as the {\it science of pure time}\endnote{Hamilton, William Rowan, {\it Theory of conjugate functions, or algebraic couples;
with a preliminary and elementary essay on algebra as the science of pure time.}
Trans. Roy. Irish Acad. 17 (1837), 293-422.}. In Hamilton's doctrine,  {\it time intuition}  is not a lesser player than the geometric intuition. He proposed that algebra and in particular the number concept should  be built on   our intuitive notion of  time. He thought time intuition can also be used in the program of arithmetization of analysis, understood as an attempt to rebuild all of analysis on its own solid foundations independent of geometry. 

\medskip 

  In particular  in Hamilton's essay one finds the first satisfactory definition of complex numbers as {\it ordered pairs} of real numbers ({\it number-couples} in his terms, built from his science of pure time) $(a, b)$ with clearly defined rules of addition and multiplication as we would define them today.  Thus if we have a good theory of real numbers, we shall have as  good a theory of complex numbers. In particular complex numbers found their existence and mathematical objectivity independently of Euclidean geometry, contrary to what  the complex plane of Argand and Gauss would have us believe. This was a giant step and should not be underestimated. The whole mystery surrounding  the complex numbers was thus thrown out of the window of mathematics by Hamilton. Complex numbers, he found, are no more and no less mysterious than real numbers. More significantly,  Hamilton  went on to search  for more general types of  complex numbers  and  it was  during this search  that  he discovered quaternions,  subject   to the requirement of being a  skew field and a finite-dimensional algebra over the real numbers.

\medskip

\begin{figure}[H]
\begin{center}
\includegraphics[scale=0.3]{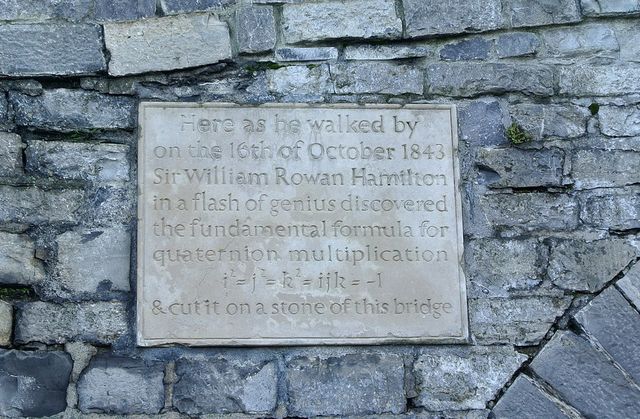}
\end{center}
\caption{Quaternion plaque on Brougham (Broom) Bridge, Dublin:
``Here as he walked by
on the 16th of October 1843
Sir William Rowan Hamilton
in a flash of genius discovered
the fundamental formula for
quaternion multiplication
$i^2 = j^2 = k^2 = i j k =  - 1$
\&  cut it on a stone of this bridge.'' (Source:  Wikipedia.)}
\end{figure}

Hamilton's conception of algebra as the ``science of pure time'' helped algebra to be liberated from geometry and attain its  own independent identity. Gradually the idea of pure time was forgotten and what was left was the fact that one can define algebraic objects like rings, fields, groups, etc. by generators and relations  without any reference to geometry. When this idea was eventually combined with the set theory of Cantor it gave birth to  modern algebra as we know it today.

\medskip

There was yet a major question in relation to the geometry of space that was posed by Leibniz  already in the 17th century  which  motivated an important  development in algebra in the 19th century. Leibniz sought an algebraic formalism to express geometric forms and their relations directly in terms of algebraic symbols. In this regard  Hamilton's quaternions capture  many features of the geometry of 2-, 3-, and 4-dimensional flat spaces in algebraic language. For example the inner product and the cross product of vectors in space are part of the quaternion product.  But this is not of much use in higher dimensions.
Hermann Grassmann's {\it Ausdehnungslehre (Extension Theory)} of 1862  goes a long way to address this issue. This book is  a rewrite of an earlier similar  work by Grassmann that was published in 1844. A related essay of 1846, a response to the above-mentioned question of Leibniz, won him a prize.
Grassmann's work was not well received by the mathematical community and except in rare cases was largely forgotten  at the  time.

  \begin{figure}[H]
\begin{center}
\includegraphics[scale=0.4]{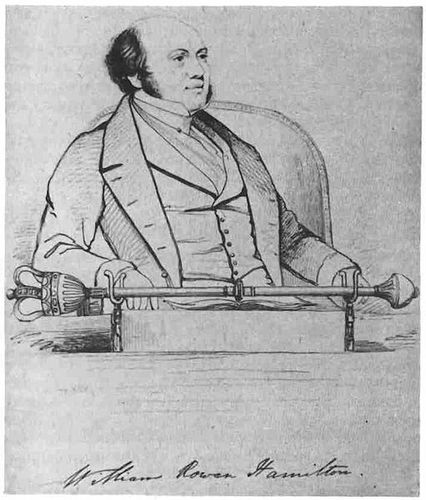}
\end{center}
\caption{Hamilton in 1842 as President of the Royal Irish Academy.}
\end{figure}

\medskip 

In his {\it Ausdehnungslehre}   Grassmann lays out purely algebraic foundations of linear algebra in $n$ dimensions. This roughly   corresponds to modern vector space theory. 
Most importantly Grassmann defined two types of products for his vectors, the   {\it inner product}   denoted by $[a|b]$,  and  the {\it outer product} denoted $[ab]$,   which is now denoted by the wedge product $a\wedge b$. They were defined in  a basis $e_i$ by relations
$$ [e_i|e_j] = [e_j|e_i] = \delta_{ij}$$
and 
$$ [e_i e_j] = - [e_j e_i], \quad \quad [e_i e_i]=0,$$
respectively. The inner product is symmetric and is what is still called an inner product. The outer product of Grassmann is antisymmetric. It is not a vector, but a new kind of entity that is sometimes called a {\it bivector.}  In a more modern notation $e_i \wedge e_j, \, i<j$ form a basis for the second exterior power.   Later in the hands of the French school of geometry, Poincar\'e, Cartan and Darboux,  the exterior product of Grassmann reached its full power in the exterior differential calculus. The  generators of the exterior algebra can be thought of as infinitesimals of first order, or square roots of zero, from which their anticommutation also follows: 
$$   dx_i =  \sqrt{0}, \quad   \quad  dx_i dx_j+dx_j dx_i=0.$$
The latter relation is equivalent to $ (dx_i+dx_j)^2=0. $
Remarkably, the exterior algebra of Grassmann turned out to be intimately related  to Pauli's exclusion principle for fermions  in quantum mechanics, and to the theory of supermanifolds and supersymmetry in physics.

\medskip

Inspired by Grassmann's work, the English  mathematician  William Kingdon Clifford (1845-1879)    saw a way to  generalize quaternions to higher dimensions and defined what we now call Clifford algebras.
Complex numbers, quaternions, Pauli's spin matrices, Dirac's gamma matrices  are all examples of Clifford algebras. In  a paper published in  1878\endnote{W. K. Clifford, {\it Applications of Grassmann's extensive algebra.} Am. J. Math., 1:350,
1878.},  Clifford  took $n$ generators $e_1, \dots, e_n$ and imposed the relations
$$ e_i e_j +  e_j e_i  = -2  \delta_{ij}$$
to define a real associative algebra $\mathrm{Cl}_n$. For $n=0, 1, 2$ one obtains the (skew) fields $\mathbb{R}, \mathbb{C}, \mathbb{H}$ respectively, but for higher $n$ this algebra is no longer  a skew field. In a more modern language, the above definition amounts to choosing an orthonormal basis for a real $n$-dimensional inner product space (Euclidean space) and presenting the Clifford algebra of $(V, B)$ in that basis.  
  Many properties of the Clifford algebras were  only discovered much later.
For example, real Clifford algebras of Euclidean spaces have a remarkable 8-fold periodicity:
$$ \mathrm{Cl}_{n+8} = \mathrm{Cl}_n \otimes M_{16}(\mathbb{R}).$$
Combining this periodicity with the following table, we get  a complete classification of all the real Clifford algebras $\mathrm{Cl}_n$:

\vskip 0.5cm
\begin{center}

\begin{tabular}{l*{9}{c}}

{\bf n}           & 0 & 1 & 2  & 3& 4  & 5 & 6& 7&8 \\
\hline
$\mathrm{Cl}_n$ & $\mathbb{R} $ &  $\mathbb{C} $ &  $\mathbb{H} $ &   $\mathbb{H}\oplus\mathbb{H}$ &   $M_2(\mathbb{H}) $ &   $M_4(\mathbb{C}) $&  $M_8(\mathbb{R})$  & $M_8(\mathbb{R})\oplus M_8(\mathbb{R})$ & $M_{16}(\mathbb{R})$   \\

\end{tabular}
\vskip 0.5cm
Periodic table of real Clifford algebras
\end{center}

The structure of Clifford algebras simplifies  quite a bit after complexification. Let $\mathbb{C}\mathrm{l}_{n}:= \mathrm{Cl}_n \otimes \mathbb{C}$. We have now a twofold periodicity 
$$ \mathbb{C}\mathrm{l}_{n+2} = \mathbb{C}\mathrm{l}_n \otimes M_{2}(\mathbb{C}).$$
Combined with the isomorphisms
$$ \mathbb{C}\mathrm{l}_{0} = \mathbb{C} , \quad \quad \mathbb{C}\mathrm{l}_1 =  \mathbb{C} \oplus \mathbb{C},$$
it gives the structure of complex Clifford algebras as 
$$\mathbb{C}\mathrm{l}_{2n} = M_{2^n}(\mathbb{C}), \quad \quad  \mathbb{C}\mathrm{l}_{2n+1} = M_{2^n}(\mathbb{C})
\oplus M_{2^n}(\mathbb{C}).$$
Now the relation $\mathbb{C}\mathrm{l}_{2n} = M_{2^n}(\mathbb{C}) = \mathbb{C}^{2^n} \otimes (\mathbb{C}^{2^n})^*,$ which we write as 
$$ \sqrt{\mathbb{C}\mathrm{l}_{2n}} = S_{2n},$$
where $S_{2n}=\mathbb{C}^{2^n}$ is the spinor space,
shows that the complex Clifford algebras in even dimensions  have  a  square root in terms of spinors. This square root is not canonical:  it  depends on the choice of a so-called polarization, a point we shall not pursue  here. This, in fact, is  the reason  why an oriented Riemannian  manifold need not have a spin$^c$ structure, nor the Dirac operator that comes with one.

\begin{figure}[H]
\begin{center}
\includegraphics[scale=0.4]{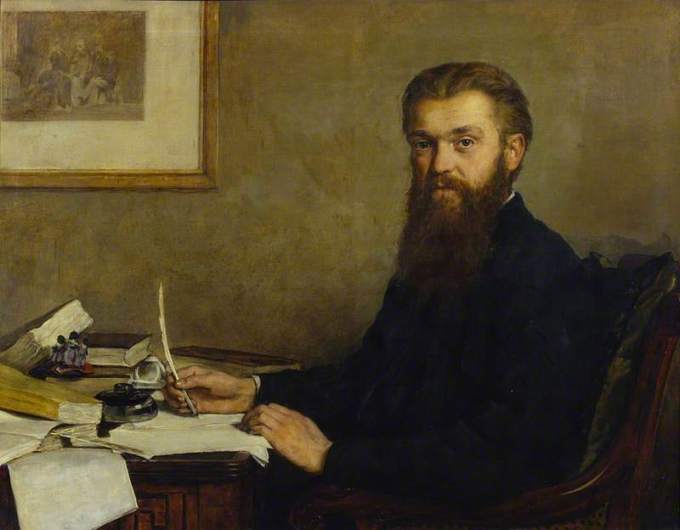}
\end{center}
\caption{William Kingdon Clifford (1845-1879).}
\end{figure}

 Clifford algebras are deformations,  or  quantizations,  of Grassmann algebras.  The latter are inherently tied up with fermions. So we can think of Clifford algebras as  models of fermions in quantum mechanics. In fact if we introduce a parameter $h$ in the defining relations for a Clifford algebra, we obtain a family of algebras parametrized by $h$, given by relations
$$ e_i e_j +  e_j e_i  = -2 h \delta_{ij}.$$
For $h=1$ we have the original Clifford algebra  while  for $h=0$ we have the Grassmann algebra. A similar relation holds    between Weyl algebras and polynomial algebras. Indeed the family of algebras defined by relations
$$ q_i p_j - p_j q_i  = h \delta_{ij}, \quad q_i q_j = q_j q_i, \quad p_i p_j = p_j p_i$$
interpolates between the Weyl algebra at $h=1$ and the  polynomial algebra at  $h=0$.  The Weyl algebra is of course the algebra of bosonic quantum observables. It is  also the algebra of differential operators  with polynomial coefficients on a flat space. In a similar way we can think of Clifford algebras as the algebra of fermionic differential operators  acting on classical fermions. These algebraic relations between classical and quantum, and between bosons and fermions, are captured in the following diagram:

\vskip 1cm

\begin{center}
\fbox{\begin{minipage}{30em}

    \begin{tabular}{ccc}
         & {\bf classical}  & {\bf quantum} \\
           {\bf boson}    &     Polynomial Algebra    &     Weyl Algebra   \\
                          &      &             \\
            {\bf fermion}    &     Grassmann Algebra     &     Clifford Algebra   \\
    \end{tabular}
   \end{minipage}}

 \vskip 0.3cm The magic square of quantization

\end{center}
 
 \medskip

For   another example,  let us look at {\it theta characteristics}  on a  Riemann surface. They  provide a natural way to define a \emph{square root} of the canonical line bundle and are closely related to \emph{spin structures} on the surface. These objects play a fundamental role in algebraic geometry, number theory, moduli  space theory, and mathematical physics.
Let \( X \) be a compact Riemann surface of genus \( g \), and let \( K_X \) denote its \emph{canonical line bundle}, which is another name for the holomorphic cotangent bundle of \( X \). A \emph{theta characteristic} on \( X \) is a holomorphic line bundle \( L \) satisfying the condition:
\[
L^{\otimes 2} \cong K_X.
\]
That is, \( L \) is a \emph{square root} of the canonical line bundle. The space of such line bundles is denoted  by:
\[
\Theta(X) = \{ L \in \mathrm{Pic}(X) \mid L^{\otimes 2} = K_X \},
\]
where $\mathrm{Pic}(X) $, the Picard group of $X$,  is  the space of isomorphism classes of line bundles on $X$. Its group structure comes from the tensor product of line bundles. 
It can be shown  that a theta characteristic \( L \) on \( X \) corresponds to a \emph{spin structure}, which,  as we indicated earlier, is a way of lifting the \emph{frame bundle} of \( X \) to a double cover associated with the spin group.  For a Riemann surface of genus $g$, there are exactly 
\( 2^{2g} \)  distinct theta characteristics.

\medskip

For  genus \( g = 0 \), the Riemann sphere \( \mathbb{P}^1 \) has a canonical bundle given by:
\[
K_{\mathbb{P}^1} = \mathcal{O}(-2),
\]
where $\mathcal{O}(k)$, $k \in \mathbb{Z}$, is the unique line bundle of degree $k$ on \( \mathbb{P}^1 \). 
A theta characteristic is a holomorphic line bundle \( L \) satisfying:
\[
L^{\otimes 2} \cong K_{\mathbb{P}^1}.
\]
The only possible solution is:
\[
L = \mathcal{O}(-1),
\]
the tautological line bundle.

\medskip 

For an elliptic curve \( E \) given in Weierstrass form
\[
y^2 = x^3 + ax + b,
\]
the canonical bundle is identified with its structure sheaf 
$K_E = \mathcal{O}.$
Theta characteristics are solutions to:
\[
L^{\otimes 2} \cong K_E = \mathcal{O}.
\]
In this case the theta characteristics correspond to the \( 2 \)-torsion points of the Jacobian \( \mathrm{Jac}(E) \cong \mathrm{Pic}^0 (E) \cong E \), and we obtain:
\[
\Theta(E) = \left\{ 0, \frac{1}{2}, \frac{\tau}{2}, \frac{1}{2} + \frac{\tau}{2} \right\},
\]
where \( \tau \) is the modular parameter of the elliptic curve.
Theta characteristics are closely related to classical theta functions. The general theta function is defined as:
\[
\theta \begin{bmatrix} a \\ b \end{bmatrix} (z, \tau) = \sum_{n \in \mathbb{Z}} e^{\pi i (n + a)^2 \tau} e^{2\pi i (n+a)(z + b)},
\]
where \( (a,b) \) are the theta characteristic parameters. The classical theta functions of Jacobi
\[
\theta_1, \theta_2, \theta_3, \theta_4
\]
correspond to the four theta characteristics on an elliptic curve.

\medskip 

For our next example, let us look at the square root of symplectic actions and the  emergence of the 
{\it metaplectic group.}
In classical mechanics, the phase space is \( \mathbb{R}^{2n} \), with coordinates \( (q, p) \) (positions and momenta).
The group of linear transformations preserving the canonical symplectic form
\[
\omega = \sum_{i=1}^n dq_i \wedge dp_i
\]
is the symplectic group \( \mathrm{Sp}(2n, \mathbb{R}) \).
A matrix \( M \in \mathrm{Sp}(2n, \mathbb{R}) \) acts linearly on \( (q, p) \) and preserves \( \omega \).
In quantum mechanics, transformations between position and momentum are performed by the Fourier transform.
However, implementing the action of \( \mathrm{Sp}(2n, \mathbb{R}) \) on wave functions leads only to a \emph{projective representation}: transformations are determined up to a phase factor.
To resolve this, one introduces the \emph{metaplectic group} \( \mathrm{Mp}(2n, \mathbb{R}) \), which is a double cover of the symplectic group:
\[
1 \longrightarrow \mathbb{Z}_2 \longrightarrow \mathrm{Mp}(2n, \mathbb{R}) \longrightarrow \mathrm{Sp}(2n, \mathbb{R}) \longrightarrow 1.
\]
The metaplectic group acts linearly (unitarily) on the Hilbert space \( L^2(\mathbb{R}^n) \), lifting the projective representation to a true representation.
Thus, the metaplectic group represents a sort of \emph{square root} of the symplectic group's action at the quantum level.
For a concrete example, 
consider the symplectic matrix
\[
F = \begin{pmatrix} 0 & 1 \\ -1 & 0 \end{pmatrix}.
\]
This matrix swaps \( q \) and \( p \) (up to a sign) and preserves the symplectic form \( dq \wedge dp \).
In the quantum setting, \( F \) corresponds to the Fourier transform on wave functions.
Explicitly, for \( f \in L^2(\mathbb{R}) \),
\[
(\mathcal{F}f)(p) = \int_{\mathbb{R}} e^{-2\pi i p q} f(q)\, dq.
\]
Thus, \( F \) acts (up to phase) as the Fourier transform.
The metaplectic lift \( U(F) \) acts as
\[
U(F)f(q) = \gamma \int_{\mathbb{R}} e^{-2\pi i q q'} f(q')\, dq',
\]
where \( \gamma \) is the phase factor that the metaplectic representation forces,
\[
\gamma = e^{-i\pi/4},
\]
so that \( U(F)^4 = -\mathrm{Id} \) and \( U(F)^8 = \mathrm{Id} \).
Thus, \( U(F) \) is the Fourier transform up to a precise, necessary phase correction.
Since $F^4=\mathrm{Id}$ in $\mathrm{Sp}(2,\mathbb{R})$ while $U(F)^4=-\mathrm{Id}$, the action is a true representation not of the symplectic group but of its double cover, the metaplectic group.
The metaplectic group corrects the quantum implementation of symplectic transformations by lifting them to true unitary representations, revealing an elegant ``square root'' structure underlying the Fourier transform and symplectic geometry. For more  on this we refer to the article of A. Weil, the book of Jean Leray,  and the  book by D. Mumford\endnote{André Weil, {\it Sur certains groupes d'opérateurs unitaires}, Acta Mathematica, 111 (1964), pp. 143-211. \\
Leray, J. (1981). {\it Lagrangian Analysis and Quantum Mechanics: A Mathematical Structure Related to Asymptotic Expansions and the Maslov Index.} Cambridge, MA: MIT Press.\\
David Mumford, {\it Tata Lectures on Theta I, II, III,} Birkhäuser, 1983, 1984, 1991.}.
This story,  over finite fields,  takes a very interesting twist which can be found in the article of Gurevich and Hadani\endnote{Gurevich, S.,  and  Hadani, R. (2008). {\it The geometric Weil representation.}  Selecta Mathematica, New Series, 13, 465-481.}.

\medskip 

 For our final example, let us see  how \(\sqrt{dt}\) gains meaning in the context of {\it Brownian motion. }  The calculus  of Newton and Leibniz  is built on the experimental fact that there are many useful functions in nature whose increments $f(t+dt)-f(t)$  are proportional  to $dt$.  In this setting  expressions involving \(\sqrt{dt}\) are not typically meaningful. 
However, in \emph{stochastic calculus}, particularly in the study of \emph{Brownian motion} and \emph{Itô calculus}, the term \(\sqrt{dt}\) gains mathematical significance due to the scaling properties of Brownian motion.
A \emph{Brownian motion} (or \emph{Wiener process}) \( W(t) \) is a stochastic process which, among other conditions, has   \emph{normally distributed increments}. That is,   the increment \( W(t+dt) - W(t) \) follows a normal distribution:
    \[
    W(t+dt) - W(t) \sim \mathcal{N}(0, dt).
    \]
    Since the increment \( W(t+dt) - W(t) \) has variance \( dt \), its standard deviation is \( \sqrt{dt} \). This motivates the representation:
\[
W(t+dt) - W(t) = \xi \sqrt{dt},
\]
where \( \xi \sim \mathcal{N}(0,1) \) is a standard normal random variable.
This equation highlights the fact that while Brownian motion is \emph{not differentiable}, its infinitesimal increments scale as \( \sqrt{dt} \), which is fundamental to Itô calculus.  There is no need to go any deeper into this subject,   and we just end by saying  that the square of an infinitesimal Brownian increment is of order \( dt \):
\[
(dW_t)^2 = dt.
\]

\begin{figure}[H]
\begin{center}
\includegraphics[scale=0.35]{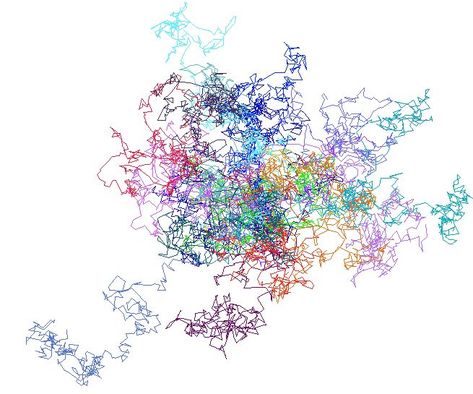}
\end{center}
\caption{Brownian motion.}
\end{figure}

 \newpage
\theendnotes
\setcounter{endnote}{0}

\chapter{Geometry  and spectrum }
\label{GeomSpec}

\begin{quote}
{\it ``It is here that there arises the mathematical problem to prove that the number
of sufficiently high overtones which lie between $\nu$ and $\nu + d\nu$ is independent of the shape of the enclosure and is simply proportional to its volume. For several simple shapes for which calculations can be carried out, this theorem will be verified in a Leiden dissertation. There is no doubt that it holds in general even for multiply connected spaces.''}\\  ― H. A. Lorentz\footnote{Old and new problems
of physics, Wolfskehl lecture, G\"{o}ttingen University, October 1910.}
\end{quote}

 In the previous    chapters we followed  the   fascinating, largely independent   development of ideas  of {\it spectrum} and {\it geometry}.   We saw that challenges  posed by {\it spectroscopy},  and other riddles of classical physics,  led to  the advent of quantum mechanics as a necessary theoretical foundation to understand the spectral lines of atoms and molecules.    We also saw that the  differential geometry of Riemann and its extensions, like the geometry of fiber   bundles and classical gauge theory, turned into a well-developed mathematical formalism which  proved  essential for the general theory of relativity and particle physics. 

\medskip 

In this chapter, we shall see that the gap  between geometry and spectrum   was eventually bridged thanks to the   creation  of  a new field  called {\it spectral geometry}.   To this end  we shall  first  discuss the emergence of the concept of spectrum in mathematics and the role that it plays in algebra, analysis, and mathematical physics. Basically, we shall see that  anytime we try to solve an equation, be it algebraic or analytic,  spectrum shows its beautiful head!  We shall  then see that the   first precise and universal result in spectral geometry was   conjectured by physicists Lorentz and Sommerfeld around 1910. This conjecture was   then  almost immediately proved by a young mathematician, Hermann Weyl,  in 1911 and  led to   the creation of the field of {\it spectral geometry},  a subject  which   studies the relation between  spectrum   and  shape, that is, between   spectrum and geometry.    In later  chapters we shall see how the  ideas of spectral geometry lead to a new notion of space, which we call a  {\it spectral  shape},   and to   noncommutative geometry.

\medskip 

This happy confluence of ideas of {\it spectrum} and {\it shape}  had yet another interesting consequence.  We shall see that as a result of it  a wide gap between geometry and quantum physics was also filled.  In fact,  at first there seemed  to be  no trace of geometry in quantum mechanics. The quantum landscape of Hilbert spaces and operators on them seems  so far apart from the geometric world of configuration spaces of classical mechanics and forces that are responsible for moving objects within this milieu. In fact, classical mechanics, the classical counterpart of quantum mechanics, is fundamentally a geometric theory, rooted in the language of phase spaces, symplectic geometry, and trajectories. By contrast, quantum mechanics, as originally formulated, appears predominantly algebraic, relying on operators, Hilbert spaces, and abstract algebraic structures. How did this shift occur? Why does geometry seem to retreat in the transition to what is regarded as a more fundamental description of nature? Has God ceased to be a geometer, as Plato once mused?\endnote{The expression ``God is a Geometer'' is  attributed to Plato. In his book  {\it Timaeus} Plato theorized that the four basic elements must be composed of tiny solids in the form of Platonic figures. Thus, fire must be a tetrahedron, earth must consist of cubes, water is formed by an icosahedron, and air is an octahedron.   The fifth regular solid, the  dodecahedron, he suggested,  represents the entire universe. Also, it is often said, though not verifiable, that over the entrance to the Academy of Plato was inscribed  ``Let no one ignorant of geometry enter here.'' } Not at all!  In fact we shall see that spectral geometry provides meaningful relations 
between, for example,  volumes  in phase space and energy levels of a  quantum system, or between lengths of periodic orbits and the density of states via  trace formulas.  The theory  also explains the apparently ad hoc  Bohr-Sommerfeld quantization rules as emerging naturally from semiclassical approximations that link geometry to quantum mechanics.

\medskip

 \medskip

\section{Eigenvalues and eigenvectors}
\begin{quotation}
\noindent {\it ``The term matrix might be used in a more general sense, but in the present memoir I consider only square and rectangular matrices.\dots In this restricted sense,  a set of quantities arranged in the form of a square, e.g. 
\begin{equation*}
   \begin{pmatrix} 
   a  &  b  & c  \\
   a'  &  b'  & c'  \\
 a''  &  b''  & c''  \\
   \end{pmatrix} 
\end{equation*}
is  said to be a matrix.''} \\
  ― Arthur Cayley\endnote{A. Cayley,  A memoir on the theory of matrices. Phil. Trans. 148 (1858), 17-37. Cayley's notation for a matrix is slightly different than the modern notation we use here. }

\end{quotation}

In the year 1858  the British  mathematician Arthur Cayley (1821-1895) published a memoir in which  he introduced a new algebraic system with far-reaching consequences for mathematics,  physics,   and science in general. He defined a {\it matrix}  as a rectangular array of numbers and defined operations like addition and   multiplication for matrices.  He observed that the multiplication is {\it associative}, i.e.,  
$$A (BC) =  (AB) C,$$ but is not necessarily {\it commutative}, that is, in general 
$$AB \neq BA.$$
  This lack of  commutativity is most striking since till then only the quaternions of Hamilton and Grassmann's exterior algebra were known to form an  associative but not commutative algebraic system.  Cayley's algebra takes its most beautiful form when we consider square matrices of a fixed size. The entries of the matrix can be  from a  (not necessarily commutative)   ring. The geometry behind matrices as linear transformations of a linear space was  known  to Cayley, and that was certainly  behind the otherwise strange-looking matrix multiplication rule.  We need not define this rule  again here. But what is important here is the purely algebraic approach that Cayley  chose to define  his {\it matrix algebra}  and that is exactly what opened the door for further progress and allowed even new geometries to be studied  using  this purely algebraic construction. For example,  we can now consider affine or projective geometry  over finite fields $\mathbb{F}_q$  or over $p$-adic numbers $\mathbb{Q}_p,$ 
purely algebraically.  Matrix algebra  also  proved indispensable  in  the study of  {\it hypercomplex numbers}, in group representation theory,  in the quantum mechanics  of Heisenberg, and in operator algebras.

\medskip 

In many ways, matrix multiplication embodies the very essence of noncommutativity. Indeed, matrices provide the most accessible and ubiquitous examples of noncommutative structures, where the order of multiplication fundamentally matters. This is not merely a special property of matrices, but reflects a deeper algebraic principle: any finite-dimensional associative algebra over a field can be faithfully represented as a subalgebra of a matrix algebra. In other words, the universe of matrices is rich enough to capture all finite-dimensional associative algebras.
Remarkably, this insight extends beyond finite dimensions. If one allows for matrices of infinite size, interpreted rigorously as endomorphisms of infinite-dimensional vector spaces, the same principle holds: general algebras, even in infinite-dimensional settings, find a natural home as algebras of linear operators, each acting on itself by multiplication.

\medskip 

Historically, matrices and the algebraic structures they generate were not merely abstract curiosities; they played a central role in guiding the development of modern mathematical analysis. David Hilbert's groundbreaking work on integral equations was fundamentally inspired by analogies with finite matrices, leading to the formulation of spectral theory, namely the study of eigenvalues and eigenvectors and their natural extensions  in infinite dimensions. This line of thought laid the foundation for the modern theory of operators on Hilbert spaces and ultimately culminated in the work of von Neumann, who systematically developed the theory of rings of operators, now von Neumann algebras, while $C^*$-algebras came from Gelfand and Naimark (1943). In this sense, the simple, yet profound, algebra of matrices serves as both the conceptual origin and the enduring example  of noncommutative mathematics.

\medskip

 Given a square matrix $A$, the equation
\begin{equation}Ax =\lambda x, \quad \quad x\neq 0 \label{ev}
\end{equation}
holds the key to understanding the nature of the matrix $A$. Here the scalar $\lambda$ is called an eigenvalue and the nonzero vector $x$ is called an eigenvector of $A$. Eigenvalues are obtained by solving the {\it characteristic equation}
\begin{equation} \text{det} (A-\lambda I)=0. \label{cp}
\end{equation}
Students  encounter  these notions  in their undergraduate courses. They  are  told that the set of all eigenvalues  of $A$ is called the {\it spectrum} of $A$, and perhaps some among them may wonder if there is any relation with the light spectrum or spectroscopy that they are taught in other courses. They are also told that the spectrum  can  be characterized alternatively as
\begin{equation}\text{spec} (A) = \{ \lambda; \; A-\lambda I \; \mbox{is {\it not} invertible} \}, \label{spec} 
\end{equation}
without any reference to any equation like \eqref{cp}.  Now this reformulation is significant for  at least two reasons. First of all, here $A$ can now be taken to be a  {\it linear operator}   and not a  matrix anymore. Secondly, and more importantly, when we pass to infinite dimensions, in general \eqref{cp} makes no sense, but  \eqref{spec}  gives us the correct definition of the spectrum of a linear operator.  But we are now getting ahead of ourselves and so let us go back to the much simpler world of finite matrices and matrix algebras.   

\medskip

In fact, these  twin notions of eigenvalue and eigenvector appeared, under different names,     long before modern concepts  of linear algebra like vector spaces, 
linear operators   or even matrices   were introduced into mathematics. Perhaps one of the first places where  eigenvalues and eigenvectors appeared is in Lagrange's theory of {\it small oscillations} and {\it normal modes} of a mechanical system near its equilibrium point. A full account of this theory was published by Joseph-Louis Lagrange in his 1788  major work, {\it M\'{e}canique analytique}.  Let $q \in \mathbb{R}^n$ denote the position of a system with $n$ degrees of freedom. In his book,  following his earlier work,   Lagrange, using the so-called Euler-Lagrange equations,  derived the system of ordinary differential  equations 
$$A\ddot{q}= -B q.$$
Here the matrices $A$ and $B$ define the quadratic forms $T$  and $U$, which approximate the {\it kinetic energy} and the {\it potential energy}  of the system near its equilibrium point, which we assume to be the origin, 
$$ T= \frac{1}{2} (A\dot{q}, \dot{q}), \quad \quad U= \frac{1}{2}(Bq, q),$$
where now $q$ is an approximation to the actual position of the system near the origin. 
He then  showed that there is  a change of coordinates  $Q = Cq$ in which  the system  decouples  into $n$ independent equations
$$ \ddot{Q}_i = -\lambda_i Q_i.$$
  When all $\lambda_i > 0$, the origin  is  a {\it stable equilibrium} point and the  motion is (approximately) a superposition of independent harmonic oscillators (normal modes) with frequencies $\sqrt{\lambda_i}$. 
Lagrange also showed that the squares $\lambda_i$ of these frequencies are solutions of the so-called {\it secular equation}
$$ \text{det} (B- \lambda A)=0. $$

\medskip

\medskip 

In modern times,  understanding  the structure of eigenvalues and eigenvectors of large matrices with non-negative entries  has proved crucial for the success of internet communication and {\it search  engines} and for neural networks and artificial intelligence.   In this regard, sometimes the mathematics that was discovered decades 
ago comes in  handy.  For example,  the {\it PageRank algorithm} employed by Google is just an innovative application of the {\it Perron-Frobenius theorem} proved around 1910.  Let us briefly explain this.  Each time  you give a  phrase   to Google to be searched,  the result comes as a  ranked list of webpages containing that phrase. How is this done? To do this, Google  first defines a large directed  graph whose vertices are all webpages in the world and whose directed edges are hyperlinks between them. A first attempt at ranking the pages can be to define a probability vector where the weight of each page is defined using the weights of all pages that link to it. The actual ranking is defined  using a stochastic matrix $G$,  the {\it Google matrix},
$$ G = \alpha S + (1-\alpha) \frac{1}{n} B,$$
where  $S$  is defined using the  directed hyperlink  graph, $B$ is a matrix with all entries equal to 1, and   $n$ is the number of webpages in the world.  Here   $0< \alpha < 1$ is a parameter to guarantee that $G$ is ergodic.
The ranking  vector is the {\it equilibrium distribution} $P$ defined by $G P =P.$ By the general Perron-Frobenius theorem this vector exists and is unique. Moreover,   $P$, the fixed point,  can be computed via iteration as the  limit $P = \lim_{k\to \infty} G^k P_0$,  starting from any initial probability distribution $P_0.$

\vskip 0.7cm

\begin{center}
\centering
\includegraphics[scale=0.25]{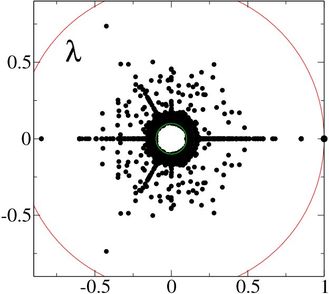}\\
\smallskip 
\smallskip
  Distribution of eigenvalues   in the complex plane for the Google matrix 
 of the Linux Kernel version 2.6.32 with matrix size 
$N=285509$ at 
$\alpha =0.85.$\endnote{L. Ermann, A. D. Chepelianskii and D. L. Shepelyansky, Fractal Weyl law for Linux Kernel architecture. The European Physical Journal B 79 (2011), 115-120.}
 
\end{center}

    Ideas of eigenvalue, eigenvector, and canonical forms for matrices developed in the 19th century into an elaborate theory which now forms the backbone of modern linear algebra.  But, as far as eigenvalues and eigenvectors  are concerned,  the most important development in the 19th century was passing from {\it finite dimensions}  to {\it infinite dimensions}, and from Euclidean space to spaces of functions.  This was motivated  not by a desire to generalize but   by a need to understand and solve 
partial differential equations of mathematical physics. The three most important equations among them were 
the wave equation  of d'Alembert,  the heat equation  of  Fourier and Laplace's equation.  Let us briefly recall them now.

\medskip

Building on earlier work by Brook Taylor (1685-1731), the one-dimensional wave equation was discovered in 1747 by  the great French mathematician and a co-founder of the {\it Encyclop\'{e}die}, Jean le Rond d'Alembert (1717-1783).  The opening line in d'Alembert's paper beautifully captures the essence of his discovery of  the fact that a vibrating medium like a violin string can oscillate in far more complicated  ways than what was thought before him:
\begin{quote}
{\it ``I propose to show in this Memoir, that there is an infinity of other curves than the Companion of the elongated Cycloid (the sine curve), which satisfy the Problem in question."}
\end{quote}
In particular d'Alembert  showed that  the general solution of the wave equation (with speed $c$) is of the form 
$u(x, t) = f(x-ct) + g(x+ct)$ for two arbitrary functions  $f$ and $g$.

The wave equation of d'Alembert was soon  generalized by Euler  to  three dimensions. In general  the wave equation reads 
$$ \frac{\partial^2 u}{\partial  t^2} =  - c^2 \Delta u,$$
where $\Delta$ is the Laplace operator
$$ \Delta u = -\left(\frac{\partial^2 u}{\partial  x_1^2} + \cdots +  \frac{\partial^2 u}{\partial  x_n^2}\right),$$
and $c$ is the speed of the wave.

 \vskip 0.5cm

\begin{figure}[H]
\begin{center}
\includegraphics[scale=0.5]{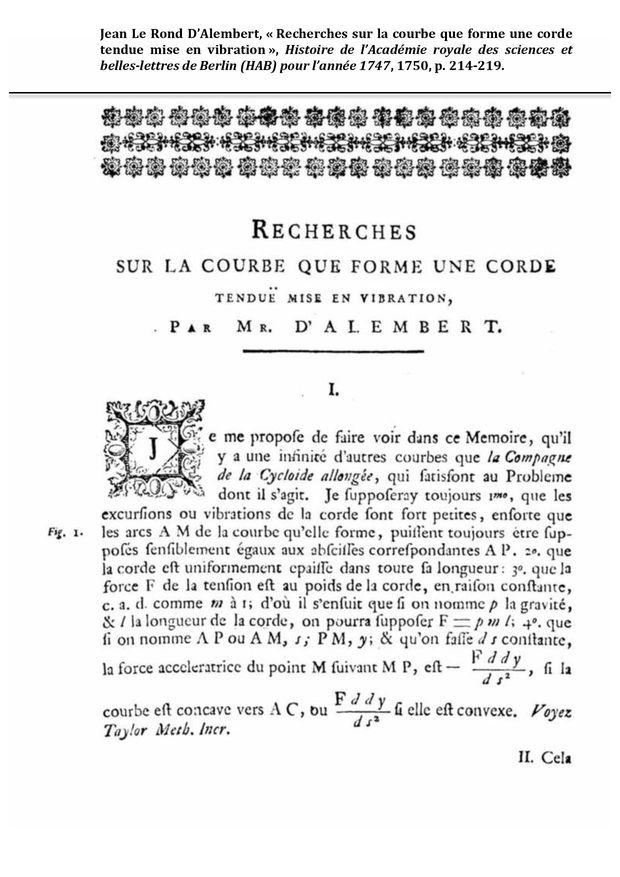}
\end{center}
\caption{The first major partial differential equation of mathematical physics, d’Alembert’s wave equation, 
was discovered  in 1747.}
\end{figure}

The heat equation  was discovered by Joseph Fourier (1768-1830)  and presented in a monograph to  the Institut de
France in 1807. The equation and the method he proposed  to solve it, namely the expansion of functions in Fourier series and Fourier integrals,   were  eventually   published in  his magnificent book,  {\it Th\'{e}orie analytique
de la chaleur} of 1822.  The heat equation reads 
 $$ \frac{\partial u }{\partial t} = - \alpha \Delta u,$$
 where $\alpha$ is the diffusion constant of the medium, and $u =u(x, t)$ is the temperature at the point $x \in \mathbb{R}^n$ at time $t$.   This analytical approach not only solved the heat problem but also laid the foundation for modern mathematical physics and harmonic analysis. 

\medskip 

Starting in the early 20th century, it was gradually understood that Fourier analysis, originally developed to study heat conduction and periodic phenomena, has a far-reaching generalization through the lens of \emph{group representation theory} and the mathematical study of \emph{symmetries}. At its core, classical Fourier series decompose functions on the circle group \( \mathbb{T} \) into linear combinations of characters, which are one-dimensional representations of the group. This idea extends beautifully to functions on more general groups, particularly locally compact abelian groups, via \emph{Pontryagin duality}, and even further to non-abelian groups through \emph{harmonic analysis on Lie groups}. For example, the Fourier transform on \( \mathbb{R}^n \) is related to the unitary representations of the additive group \( \mathbb{R}^n \), while the Peter-Weyl theorem describes the decomposition of square-integrable functions on compact groups, such as \( SU(2) \), in terms of their finite-dimensional irreducible representations. In physics, these insights found powerful applications: Wigner used group representations to classify elementary particles under the Poincaré group, and in quantum mechanics, symmetry groups of physical systems dictate conservation laws via Noether’s theorem. Thus, what began as a tool for solving partial differential equations evolved into a unifying principle linking \emph{analysis, algebra, geometry}, and \emph{mathematical physics}, with Fourier analysis emerging as the study of how functions behave under symmetry.

\medskip 

To the classical list of fundamental partial differential equations, such as the heat equation, wave equation, and Laplace's equation,  we must add the \emph{Schr\"odinger equation}, which lies at the heart of quantum mechanics. This equation governs the time evolution of a quantum state \( \psi(t, x) \) and takes the form:
\[
i \hbar \frac{\partial \psi }{\partial t} =  H \psi,
\]
where \( H \) is the \emph{Hamiltonian operator} of the system. For a non-relativistic particle in a potential \( V(x) \), the Hamiltonian is typically given by:
\[
H = \frac{\hbar^2}{2m} \Delta + V(x),
\]
where \( \Delta \) is the Laplacian representing kinetic energy, and \( V(x) \) denotes the potential energy function. This formulation reflects a profound shift from classical to quantum thinking: instead of deterministic trajectories in phase space, the state of a system is described by a complex-valued wave function, whose evolution is governed by linear operators on a Hilbert space. Mathematically, the Schr\"odinger equation introduced deep connections between \emph{spectral theory}, \emph{functional analysis}, and \emph{operator algebras}, with the Hamiltonian playing the role of an (often unbounded) selfadjoint operator whose spectrum encodes the possible energy levels of the system. The equation also exemplifies how symmetry and conservation laws manifest in the quantum regime, leading to rich structures such as \emph{quantum harmonic oscillators}, \emph{potential wells}, and \emph{scattering theory}. From the hydrogen atom to solid-state physics, the Schr\"odinger equation has become a universal tool for describing quantum phenomena.

\medskip

To solve the heat or the wave equation on a {\it general bounded domain}  $\Omega \subset \mathbb{R}^n$ with  physically sensible boundary conditions,  
using separation of variables one arrives at the {\it Helmholtz  equation}:  to find a nonzero function  $\phi$ on $\Omega$ such that $\phi$  satisfies  the 
boundary condition and  in $\Omega$ satisfies
\begin{equation} \Delta \phi = \lambda \phi, \label{lap1}
\end{equation}
for some constant $\lambda$. We call $\phi$ a {\it normal mode}  and $\nu=\sqrt\lambda$ an {\it eigenfrequency} (with the constants set to 1).  Now we see that this Helmholtz equation is formally similar to the eigenvalue equation \eqref{ev}. But, alas,  to show that it has a solution and to say something about all possible values of  $\lambda$ or $\phi$  is  a highly non-trivial matter now. Starting with Fourier, and in the case of vibrating strings even earlier,  mathematicians started examining this question for particular domains $\Omega$  like rectangles  and  solid spheres. In these cases Fourier analysis could be used to show, at least formally, that the general solution of the heat and wave equations can be written as 
$$ u(t, x) = \sum  a_j e^{-\alpha\lambda_j t} \phi_j, \quad \quad v(t, x) = \sum  a_j e^{\pm i c k_j t} \phi_j,$$ 
where $k_j = \sqrt{\lambda_j},$  and the $\phi_j$'s are either trigonometric functions or some other special functions like Bessel functions or spherical harmonics. 

\medskip 

Let us give a simple example. In fact the simplest possible example is that of a vibrating string.  
Let $\Omega = [0, L]$ be a closed interval of length $L$. The Dirichlet eigenvalues and eigenfunctions are solutions of the boundary value problem
$$\begin{cases} -u'' =\lambda u\\
u(0)=u(L) =0
\end{cases}.
$$
They are given by
$$u_n(x) = \sqrt{\frac{2}{L}}\sin \frac{\pi n x}{L}, \quad \quad \lambda_n= \frac{\pi^2 }{L^2} \, n^2, \quad n=1, 2, 3, \cdots.$$
Note that all eigenvalues are simple. The fact that $u_n, n\geq 1$ form an orthonormal basis for $L^2 (\Omega)$ is a pillar  of  Fourier theory.  Now the general vibrations of a string  are of the form
$$ v(t, x) =  \sum_{n=-\infty}^{\infty}  a_n e^{ i \frac{c\pi n t}{L} } \sin \frac{\pi n x}{L}.$$
You see, a vibrating string has far more delicate ways to vibrate than just its normal modes,  the sinusoidal  functions.  This fact  was first discovered by d'Alembert in 1747 and was proudly announced   in the opening line of his paper.  This calculation can be easily extended to higher-dimensional box-shaped geometries. For  example, for a rectangle  with  lengths $a$ and $b,$  the   eigenvalues are  given by

$$ \lambda =  \pi^2 \left(\frac{m^2}{a^2} + \frac{n^2}{b^2}\right), \quad \quad m, n = 1, 2, 3, \dots.$$

\medskip 

For our second  example let us look at the vibrations of  a circular drum of radius $a$.  The  Laplacian in polar coordinates is given by 
$$ \Delta  u= -\left( \frac{\partial^2 u}{\partial r^2}+\frac {1}{r}\frac{\partial u}{\partial r}+\frac{1}{r^2}\frac{\partial^2 u}{\partial \theta^2}\right).    $$
Radially symmetric solutions
$$  u(r, \theta) = u(r)$$
satisfy the equation
$$  -\left( \frac{\partial^2 u}{\partial r^2}+\frac {1}{r}\frac{\partial u}{\partial r} \right)  = \lambda u,$$
or
$$ r^2 u'' + ru' + \lambda r^2 u =0.$$
This is a rescaled Bessel differential equation whose general form is 
   $$ x^2 \frac{d^2 y}{dx^2} + x \frac{dy}{dx} + (x^2 - m^2)y = 0. $$
Let $m =0$. Up to a constant factor, its  only bounded solution  is the   Bessel function of the first kind  $J_{0}(x).$ 
\begin{center} 
\includegraphics[width=4 in, height=2 in]{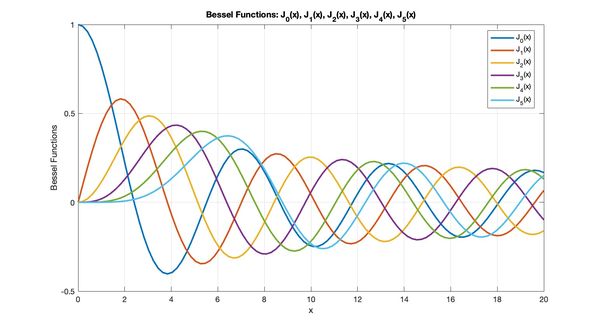}\\
Zeros of Bessel functions $J_0, J_1, J_2, \dots$
\end{center}

The Bessel function $J_0$ has an infinite number of positive roots,
$$ 0< \alpha_{01} < \alpha_{02} < \cdots. $$
Thus we have an infinite number of radially symmetric eigenfunctions of the form 
$$ u(r) = J_0\left(\frac{\alpha_{0n}}{a}r\right)$$
 with a simple eigenvalue $\left(\frac{\alpha_{0n}}{a}\right)^2$. 
More generally, we obtain the eigenfunctions 
$$ u(r, \theta) = J_m(k_{mn}r)\, e^{\pm i m \theta},\quad  m=0, 1, \dots, n=1, 2, \dots,$$
where $k_{mn}=\alpha_{mn}/a,$  with $\alpha_{mn}$ the $n$-th positive root of  $J_m$. So
$$ \text{Spec}\, (\text{circular drum}) =\{k_{mn}^2 \}.$$
That is,  the Dirichlet spectrum of a circular drum is the set of squares of the rescaled positive roots of Bessel functions $J_0, J_1, J_2, \dots$. In particular the first  eigenvalue is 
$$ \lambda_1 =  \left(\frac{\alpha_{01}}{a}\right)^2.$$
Note that this  shows that isospectral circular drums are isometric, since they have the same radius.
No explicit formula is known for these eigenvalues. Note that the eigenvalues with $m \geq 1$ have multiplicity two. Here are the approximate values of the square roots of the first 30 distinct eigenvalues of a circular drum of radius 1: 
\medskip 
\begin{small}
\begin{center}
2.40483, 3.83171, 5.13562, 5.52008, 6.38016, 7.01559,

7.58834, 8.41724, 8.65373, 8.77148, 9.76102, 9.93611,

10.1735, 11.0647, 11.0864, 11.6198, 11.7915, 12.2251,

12.3386, 13.0152, 13.3237, 13.3543, 13.5893, 14.3725,

14.4755, 14.7960, 14.8213, 14.9309, 15.5898, 15.7002.
\end{center}

\end{small}

\medskip

Let us compare   the {\it fundamental frequency} of a drum of radius $a$ with that of a string.   By definition, it  is the square root of the smallest eigenvalue
$ \lambda_1 (\text{drum}) =  \left(\frac{\alpha_{01}}{a}\right)^2$,
where  $\alpha_{01} \approx 2.40483$ is the smallest positive root of $J_0$.  We see that it is smaller than the fundamental frequency of a string of length $a$, which is 
the square root of 
$ \lambda_1  (\text{string}) = \left(\frac{\pi}{a}\right)^2.$ 
 Another big difference between a circular drum and a string is that  frequencies of a string are in arithmetic progression while  frequencies  of a drum follow no simple pattern except that they are the rescaled zeros of the Bessel functions.

\medskip 

Understanding the nature of the Dirichlet spectrum  in  \eqref{lap1} for  general domains, even for domains  with smooth boundary,  amounts to extending some aspects of Fourier analysis far beyond its original  setting   of periodic functions.
In fact,  for the spectral decomposition  to work,  one has to prove the existence  and completeness of a countable set  of eigenfunctions in some Hilbert space (usually the space of $L^2$-functions),  prove their regularity,  and show that the series indeed converge in some strong sense to guarantee that  their summation is a regular function. Not all of this could be rigorously done in the 19th century: Schwarz proved in 1885 that a membrane has a fundamental tone, and Poincar\'e in 1894 the existence of its eigenvalues, but their completeness waited for Hilbert. It was generally believed, though, that all of it must be true.

\medskip

Riemann, in his doctoral thesis of 1851 on the theory of  complex analytic functions, struggled with a similar problem: to find a function $\phi$  that takes specified values on the boundary of $\Omega$ and is harmonic inside, that is, $\Delta \phi =0$ in the interior.  He gave a ``proof,''  or, more precisely,  a plausibility argument, which without doubt he must have learned  in Dirichlet's lectures in Berlin during his student years there. The argument goes like this. Consider the set of all functions on $\Omega$  which take   specified values on the boundary of $\Omega$. The {\it Dirichlet energy} of such a function is defined as 
$$ D(\phi) = \int \left[\left(\frac{\partial \phi}{\partial x}\right)^2 + \left(\frac{\partial \phi}{\partial y}\right)^2\right] \, dx\, dy.$$  
It is easy to see, again at least formally speaking, that  critical points of $D$  are harmonic functions. Dirichlet had argued that since $D$ is non-negative, it must attain its minimum at some function, which would then be a solution to the Dirichlet problem. Uniqueness easily follows from the maximum principle for harmonic functions. This idea, which Riemann called the {\it Dirichlet principle}, was heavily criticized, and rightly so, by Weierstrass. He  gave a counterexample where a non-negative functional in a certain variational problem  did not have a minimum value.  
 A few years after his thesis,  in his Habilitation Lecture, Riemann cast  the idea of infinite-dimensional function spaces as part of his new  geometry:

\begin{quotation}
\noindent {\it ``There are manifoldnesses in which the determination
of position requires not a finite number, but either an endless
series or a continuous manifoldness of determinations of
quantity.  Such manifoldnesses are, for example, the possible
determinations of a function for a given region, the possible
shapes of a solid figure, etc.''}
\end{quotation}

During the second half of the 19th century, many mathematicians, notably Carl Neumann, Schwarz, Poincar\'e, Hadamard, and Volterra,  tried to  rigorously establish the Dirichlet principle as well as solve  the Helmholtz equation with various degrees of rigor available at the time. One decisive idea that emerged was to replace a  partial differential equation with an {\it integral equation}. Formally speaking, instead of solving $Ax= \lambda x$ one tries to solve $A^{-1} x = \lambda^{-1}x$. The point is that a differential operator is typically unbounded with respect to $L^2$ norms, while its inverse, an integral operator,  tends to be bounded and much easier to handle. This  idea gradually emerged and finally in the hands of Fredholm turned into a powerful theory of integral equations which provided the inspiration for Hilbert's spectral theory.

\section{Hilbert's spectral theory}

\begin{quotation}
\noindent {\it ``In the winter of 1900-1901 the Swedish mathematician E. Holmgren reported in Hilbert's seminar on Fredholm's first publications
on integral equations, and it seems that Hilbert caught fire at once.''} \\
  ― Hermann Weyl\endnote{H. Weyl, David Hilbert and his mathematical work. Bull. Amer. Math. Soc. 50 (1944), 612-654.}
\end{quotation}

When David Hilbert died in G\"{o}ttingen  in war-torn  Germany on February  14, 1943,  at the age of $81$,  mathematics lost one of its most influential figures  that over a period of nearly   60 years touched, shaped and transformed many  parts of it. Hilbert was born and educated in K\"onigsberg, the city of Kant and Jacobi and the old capital  of Prussia.  Hilbert's creative life can be divided into 6  periods of intensive work on a particular  topic till he felt he had reached a breakthrough in the form of a general theory, after which  he  would  switch to a different area of research. In each period he directed his immense energy and creativity, his seminar, and his many students and assistants to work on the problems that he  regarded as essential. Here is a list of topics, in  their chronological order,    that attracted   Hilbert's creative energy:

\noindent 1. Invariant theory and commutative algebra (1885-1893).\\
2. Theory of algebraic number fields (1893-1898). \\
 3.  Foundations of geometry (1898-1902).  \\
 4.  Integral equations and functional analysis (1902-1912).\\
5.  Physics (1910-1922). \\
6. Foundations  of mathematics and the formalist program (1922-1943). 

\medskip 

Hilbert was,  prima facie,  an algebraist.  Nevertheless his work on analysis (the fourth  period in the above list) is enough to put him in the ranks of the best analysts of his time.  Results that he obtained in each period  of his long career were so essential that many theorems and theories in areas that he studied   are named after him. Thus we have
Hilbert's  basis theorem, Hilbert's Nullstellensatz,   Hilbert's finiteness theorem, Hilbert's spectral theorem, Hilbert space, Einstein-Hilbert action, Hilbert's formalist program, etc.

\medskip

The most relevant period in Hilbert's mathematical activity  for us is  of course the period of 1902-1912 when for  about  10 years Hilbert and his large number  of students and assistants collectively worked on problems that were initially suggested by Fredholm's work on integral equations from 1900. Hilbert  supervised at least 69 doctoral theses with  at least 40 of them written in the period 1900-1910. Among his most notable students, Hermann Weyl, Erhard Schmidt, Hugo Steinhaus, Richard Courant, and Ernst Hellinger, all devoted their doctoral theses to spectral theory of differential and integral equations or to the Dirichlet principle. The work of Schmidt stands out particularly for its general tendency  toward giving abstract definitions and  proofs  which  did not rely on   infinite determinants or approximation by finite-dimensional matrices.  In this period Hilbert himself wrote at least 6 papers and one book on the subject of  integral equations and spectral theory.

\medskip 

In his memoir,\footnote{Born, Max. {\it My Life: Recollections of a Nobel Laureate.} New York: Charles Scribner’s Sons, 1978.} Max Born brings the Göttingen of his student days vividly to life. He describes Hilbert and Minkowski as “Castor and Pollux,” inseparable friends and intellectual allies at the heart of the department. Klein appears as a dominant figure, no longer at the height of his creative powers, yet firmly in command of everything that happened. Born writes about their personalities, their quirks, and the atmosphere they created. He recalls the many activities that filled their days: the lectures and seminars, the informal discussions, the collaborations that often sprang up on the spot. Around them gathered a circle of brilliant students and assistants, Hellinger, Toeplitz, Carathéodory, Schmidt, and many others. Born himself earned his PhD at Göttingen in 1906. His memoir preserves a unique and firsthand perspective on this extraordinary era in mathematics and physics.

\medskip 

The end result of this intensive period of work by Hilbert and his students was the creation of an abstract spectral theory in Hilbert space, and in particular  the formulation and proofs of its two major results:  the {\it spectral theorem}  for {\it compact selfadjoint operators}, operators which were first identified by Hilbert and named {\it completely continuous} by him, and the spectral theorem for bounded selfadjoint operators. This of course opened the way for von Neumann and others in the 1920s  to  extend the  spectral theorem to  all unbounded selfadjoint operators. To a large extent, the Hilbert school of spectral theory, unwittingly, developed many of the mathematical tools which proved essential for the soon-to-be-discovered  quantum mechanics of Heisenberg and Schr\"odinger.
We should add that  the final abstraction and the fully modern understanding of the theory of bounded and unbounded operators on a Hilbert space, even the very notion of an abstract  Hilbert space as we understand it today,  were created by von Neumann in his papers around  1928 and later.  These results were then   presented in his influential  book {\it Mathematische Grundlagen der Quantenmechanik}, first published in Germany in  1932.  
We shall say more about von Neumann in the next chapter, but for now let us get on with Hilbert's spectral theory from its beginnings.

\medskip

The earliest   use  of the word   spectrum in mathematics goes back to a paper of Wirtinger from 1897  on integration of hyperbolic    partial differential equations.\endnote{W. Wirtinger, Beiträge zu Riemann’s Integrationsmethode für hyperbolische Differentialgleichungen, und deren Anwendungen auf Schwingungsprobleme, [Contributions to Riemann's integration method for hyperbolic differential equations, and their applications to oscillation problems] Mathematische Annalen 48 (1897), 365-389.}    Wirtinger drew upon the similarity with the optical spectra of molecules when he used the term {\it ``Bandenspectrum''}   with reference to Hill's differential equation.
Shortly after this, the term was adopted  and made popular by Hilbert in his  work on integral equations during 1902-1912, for example  to describe the set of eigenvalues of a compact selfadjoint operator.\endnote{See:  J. Dieudonn\'{e},  History of Functional Analysis, 1981, pp. 149-150.}
That there  is  any   relation  at all between the spectrum in mathematics and the spectral lines of atoms was brought to light only after the advent of the quantum  mechanics of Heisenberg and Schr\"odinger in 1925-1926. Hilbert commented on his 
fortuitous choice of the word spectrum. As Constance Reid tells it:

\begin{quotation}
 \noindent  {\it ``I developed my theory of infinitely many variables from purely mathematical interests,'' he marvelled, ``and even called it `spectral analysis' without any presentiment that it would later find an application to the actual spectrum of physics!''}\endnote{David Hilbert, quoted in Constance Reid's Hilbert-Courant, page 183.}
\end{quotation}

Although Hilbert himself was not directly involved in the creation of quantum mechanics, his lectures and academic activities exerted a profound and, in some ways, unintended influence on its development. Many of his courses introduced mathematical methods and conceptual frameworks that later became essential tools for physicists. As Max Born recalls in his memoir, these lectures left a lasting impression on students and researchers who would go on to shape the new theory:

\begin{quote}
{\it ``I have already said that Hilbert’s regular courses were always leading into new territory. One of these was on advanced mechanics, built on the Hamilton–Jacobian methods and the idea of canonical transformations. What I learned there was later of the greatest help in the development of the mechanics of the atom, in the period (1920–25) which preceded the birth of quantum mechanics."}\\
---Max Born
\end{quote}

 The starting point of Hilbert's work on spectral theory was Ivar Fredholm's groundbreaking papers on integral equations that appeared around 1900, especially his work on {\it integral equations  of the second kind},  
\begin{equation} \phi (x) - \lambda \int_0^1k(x, y)\phi (y)dy = f(x). \label{IE}
\end{equation}
Here the kernel $k$ is a continuous function. This can be written as 
$$ (I- \lambda K) \phi = f,$$
where $K$ is the integral operator defined by $k$. 
 Fredholm  was able to define a determinant function $D(\lambda)$ for $I- \lambda K$, directly  in terms of the kernel function $k$.  Now $D$  is an {\it entire function} of $\lambda$  and in complete analogy with finite-dimensional matrices  he proved his celebrated {\it Fredholm alternative}:
 \begin{quotation}
  \noindent  Case (1): $\lambda$ is not a root of $D(\lambda)$, in which case 
the equation \eqref{IE} has a unique solution; 

\noindent Case (2): $\lambda$ is a root of multiplicity $m$ of $D(\lambda)$. Then  the corresponding homogeneous equation has at least one non-trivial solution and at most $m$ linearly independent ones. In this case \eqref{IE} has a solution if and only if $f$ satisfies the orthogonality condition
$$ \int_0^1 f(x) \psi (x)  dx =0$$
for all solutions $\psi (x)$ of the transposed homogeneous equation 
 $$\psi (x) - \lambda \int_0^1k(y, x)\psi (y)dy = 0.$$
 \end{quotation}

Using the modern language of functional analysis,  we can say Fredholm in essence had shown that $I-\lambda K$ is a Fredholm operator. In his first paper on integral equations, Hilbert adopted a different strategy to reprove Fredholm's results and then extend them far beyond their  original setting. To start,  he assumed the kernel  $k$ is  real-valued and symmetric. This allowed him to see the whole problem as an extension of the principal axis theorem for symmetric quadratic forms, well known at that time,  to an infinite-dimensional setting. This is now called  the spectral theorem for compact selfadjoint operators: 

\begin{quotation}

\noindent {\it ``My investigation will show that the theory of the expansion of arbitrary functions by no
means requires the use of ordinary or partial differential equations, but that it is the integral
equation which forms the necessary foundation and the natural starting point of a theory of
series expansion, and that  those \dots  developments in terms of orthogonal functions are
merely special cases of a \emph{general  integral  theorem} \dots 
which can be regarded as a direct extension of the known algebraic theorem of the orthogonal transformation of a quadratic form into a sum of  squares \dots
By applying my theorems there follows not only the existence of eigenfunctions in  the 
most general case, but my theory also yields, in a simple form, a necessary and sufficient condition
for the existence of infinitely many eigenfunctions.''}\\
---David Hilbert\endnote{Quoted in:  G. Birkhoff and E. Kreyszig,
``The Establishment of Functional Analysis,''
\textit{Historia Mathematica},
\textbf{11} (1984), no.~3, 258-321.}
\end{quotation}

He achieved this by approximating the integral by a Riemann sum and, using the principal axis theorem of linear algebra,  showing that the eigenvalues of the finite-dimensional approximations converge, and then that their eigenvectors give an orthonormal basis in the limit. With this, Hilbert was eventually able to prove the existence of one eigenvalue, the largest one in absolute value, and prove his  spectral theorem for compact selfadjoint operators. Soon after this, Hilbert's student Erhard Schmidt gave a more streamlined proof, without approximating by finite systems. That is the proof  we read in modern textbooks today.

\medskip

But Hilbert did not stop at the spectral theorem for compact selfadjoint operators. In his ensuing papers, he proved  his remarkable spectral theorem for bounded selfadjoint operators (bounded quadratic forms in his own language). Here one has to deal with continuous and point spectrum at the same time and the formulation of the spectral theorem is more elaborate. Finally,  Hilbert put all this spectral theory to good use, while  addressing the boundary value problems of mathematical physics like the Dirichlet problem or the Helmholtz equation.

\medskip 

\begin{center}
\centering
\includegraphics[height=290bp]{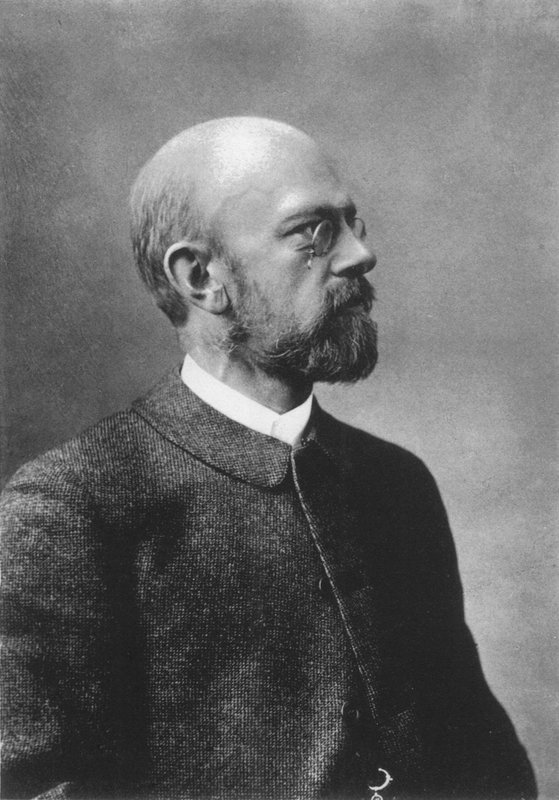}\\
\smallskip 
\smallskip
David Hilbert in 1907
 
\end{center}

     As we saw, the spectral theory of Hilbert was at first largely developed in response to problems in mathematics, and especially problems related to integral equations and the boundary value problems of mathematical physics.
A natural outgrowth of this spectral theory, the theory of  operator algebras,  like von Neumann algebras or $C^*$-algebras,    was   also at first developed 
largely independently  of geometry, and solely in response to problems in
quantum mechanics and mathematical analysis.  The deep connections between spectral theory and geometry will be studied later in this chapter.

\section{The Dirichlet principle and its justification}

As we discussed in the chapter on Riemann, he  introduced the \emph{Dirichlet principle} in his 1851 dissertation to solve boundary value problems, most notably to prove his celebrated  {\it conformal mapping theorem}. Later he  used this principle in his 1857 paper titled ``Theorie der Abel'schen Functionen" (Theory of Abelian Functions), to prove a `Hodge decomposition theorem' for differential 1-forms on a compact Riemann   surface.  This approach was later adopted and generalized by Hodge in  the 1930s  in his theory of harmonic forms on Riemannian manifolds, leading to results that became a foundation  for what is now known as Hodge theory. The principle asserts that one can find a function \( u \) minimizing the \emph{Dirichlet energy functional}
\[
\mathcal{D}(u) = \int_\Omega |\nabla u|^2 \, dx,
\]
among functions  taking a prescribed boundary value.  Riemann assumed, without a rigorous proof, that such a minimizer  always exists, an assumption that Weierstrass later criticized for lacking mathematical foundation.

\medskip

In the 1880s and early 1890s, Henri Poincaré  provided a partial vindication of Riemann's approach by developing rigorous analytic methods to solve the Dirichlet problem. By his balayage (sweeping-out) method (1890), Poincaré established the existence of harmonic functions with prescribed boundary conditions under suitable regularity assumptions, and later (1894) he used eigenfunctions for the eigenvalue problem (anticipating aspects of Hilbert space theory). While his approach did not constitute a general variational proof, it justified the use of the Dirichlet principle in many concrete cases.

\medskip

Around 1900, David Hilbert gave the Dirichlet principle a fully rigorous foundation by introducing what is now called the direct method in the calculus of variations: under suitable conditions, a minimizer of the Dirichlet energy is guaranteed to exist\endnote{Here is a quick account, in modern language, of Hilbert's justification of the Dirichlet principle (c.~1900). 
The \emph{Dirichlet problem} asks: given a bounded domain 
\(\Omega \subset \mathbb{R}^n\) with sufficiently regular boundary 
\(\partial \Omega\), and a continuous function \(\varphi\) prescribed on 
\(\partial \Omega\), find a harmonic function
\[
u \in C^2(\Omega) \cap C^0(\overline{\Omega}), 
\quad \Delta u = 0 \ \text{in} \ \Omega, 
\quad u|_{\partial \Omega} = \varphi.
\]
The \emph{Dirichlet principle} (used by Riemann) states that such 
\(u\) always exists and is unique. In fact, when \(\varphi\) is the boundary value of some function of finite energy, it minimizes the \emph{Dirichlet energy functional}
\[
E(v) = \int_\Omega |\nabla v|^2 \, dx
\]
over all functions \(v\) with boundary value \(v|_{\partial\Omega} = \varphi\). 
Minimizing \(E\) formally leads to the Euler-Lagrange equation 
\(\Delta u = 0\).

\medskip

\noindent {Weierstrass's objection:}  
In 1870, Weierstrass pointed out that a minimizing sequence may fail to 
converge in the class considered by Riemann, because no compactness argument 
was provided, and an infimum might not be attained.

\medskip

\noindent {Hilbert's resolution:}  
Around 1900, Hilbert provided the first rigorous variational existence proof in the 
setting of potential theory. His key idea was to introduce an appropriate 
\emph{complete} function space where minimization makes sense.

\begin{enumerate}
  \item \emph{Function space:} Let \(\mathcal{H}\) be the set of 
  functions \(v\) with finite Dirichlet integral and boundary value \(\varphi\), a translate of the Hilbert space of those vanishing on \(\partial\Omega\), with inner 
  product
  \[
  \langle v, w \rangle = \int_\Omega \nabla v \cdot \nabla w \, dx.
  \]
  This is essentially a precursor to the modern Sobolev space \(H^1(\Omega)\).

  \item \emph{Minimizing sequence:} In the modern form of Hilbert's argument, given a minimizing sequence \((v_k)\) with 
  \(v_k|_{\partial\Omega} = \varphi\), the parallelogram law gives, with \(m\) the infimum of \(E\) over 
  \(\mathcal{H}\), \(E(v_k-v_l)\leq 2(E(v_k)-m)+2(E(v_l)-m)\), so that \((v_k)\) is Cauchy in the Dirichlet norm.

  \item \emph{Existence of a limit:} In that form, completeness of \(\mathcal{H}\) ensures 
  the limit \(u\) exists in \(\mathcal{H}\). Using potential theory, Hilbert 
  showed that \(u\) is harmonic in \(\Omega\) and attains the boundary data.

  \item \emph{Uniqueness:} If \(u_1, u_2\) are two minimizers, their 
  difference \(w\) has zero Dirichlet integral, hence \(\nabla w = 0\) almost 
  everywhere, so \(w\) is constant; the boundary condition forces \(w=0\).
\end{enumerate}

Hilbert's work established the \emph{direct method in the calculus of 
variations},  constructing a solution via the existence of a minimizer in a 
complete space,  and revived Riemann's use of the Dirichlet principle on solid 
foundations. It anticipated the modern Sobolev space framework and influenced 
the development of functional analysis.}.
At the time, Hilbert was deeply engaged with foundational problems in analysis at Göttingen, then a major center of mathematical research.
His work on the Dirichlet principle, which avoided the pitfalls highlighted by Weierstrass’s earlier criticism of Riemann, concerned Laplace's equation, while a central case study of his theory of integral equations was the {\it Helmholtz equation}, which he treated through the Green's function. In modern terms, the problem is formulated in an abstract, infinite-dimensional inner product space, later named a Hilbert space by von Neumann, where orthogonal projection methods could be systematically applied.
By recasting the problem in terms of a compact, selfadjoint integral operator, Hilbert not only proved the existence, discreteness, and completeness of the Laplacian’s eigenvalues and eigenfunctions, but also laid the groundwork for the spectral theory of integral equations\endnote{Here is a brief account of  Hilbert's approach to the Helmholtz equation. 
Consider a bounded domain $\Omega \subset \mathbb{R}^n$ with smooth boundary $\partial\Omega$. 
The Dirichlet eigenvalue problem for the Laplacian asks for a nonzero $u$ with
\begin{equation}
\label{eq:helmholtz}
\begin{cases}
\Delta u = \lambda u, & \text{in } \Omega, \\
u = 0, & \text{on } \partial\Omega.
\end{cases}
\end{equation}
The Rayleigh quotient and variational principle are  used as follows. 
Let 
\[
R(u) = \frac{\displaystyle \int_\Omega |\nabla u|^2 \, dx}
{\displaystyle \int_\Omega |u|^2 \, dx},
\]
defined for $u \in H_0^1(\Omega) \setminus \{0\}$.  
The first eigenvalue $\lambda_1$ is given by
\[
\lambda_1 = \min_{u \in H_0^1(\Omega)\setminus\{0\}} R(u),
\]
and the minimum is attained by some $u_1$, which is the first eigenfunction.
Let $u_1, \dots, u_{k-1}$ be orthonormal eigenfunctions corresponding to 
$\lambda_1, \dots, \lambda_{k-1}$. Then
\[
\lambda_k = \min_{\substack{u \in H_0^1(\Omega) \setminus \{0\} \\ \langle u, u_j \rangle_{L^2} = 0 \ \forall j<k}} R(u).
\]
This variational characterization of the eigenvalues goes back to Rayleigh; Weyl and Courant developed it into the \emph{min--max principle}.
Next, let us recall the integral operator formulation of the problem. 
Let $G(x,y)$ be the Green's function for the Dirichlet Laplacian on $\Omega$. 
Equation \eqref{eq:helmholtz} can be written as
\[
u(x) = \lambda \int_\Omega G(x,y) \, u(y) \, dy.
\]
Define the integral operator
\[
(Ku)(x) = \int_\Omega G(x,y) \, u(y) \, dy.
\]
Hilbert proved that $K$ is a compact, selfadjoint operator. By his theory of compact selfadjoint operators (Hilbert-Schmidt theory), we conclude: 
\begin{itemize}
    \item The nonzero spectrum of $K$ consists of real eigenvalues $\{\mu_k\}$ with finite multiplicity, $\mu_k \to 0$.
    \item The corresponding eigenfunctions $\{u_k\}$ form an orthonormal basis of $L^2(\Omega)$.
\end{itemize}
Since $\lambda = 1/\mu$, this yields a discrete sequence of Laplacian eigenvalues
\[
0 < \lambda_1 < \lambda_2 \le \lambda_3 \le \cdots \to \infty,
\]
with $u_k$ solving \eqref{eq:helmholtz}.
Hilbert's method gave the first rigorous proof of the completeness of the eigenfunctions for the Helmholtz equation (Poincaré having proved the existence of the eigenvalues in 1894), uniting:
\begin{enumerate}
    \item Variational minimization (Dirichlet principle).
    \item Orthogonal projection methods in a complete inner product space ($H_0^1(\Omega)$).
    \item Compact selfadjoint operator theory.
\end{enumerate}}.  Hilbert's  framework became a model for rigorous analysis in mathematical physics, profoundly influencing Hermann Weyl’s asymptotic theory of eigenvalues, which we shall meet soon in this chapter,  and the eventual formulation of the spectral theory central to quantum mechanics.

\section{Ignoramus et ignorabimus}

\begin{quote}
{\it ``Tolstoy explains somewhere why `Science for Science's Sake' is, in his eyes, an absurd concept. We cannot know all the facts, since their number is practically infinite. We must choose; therefore, can we base this choice on the mere whim of our curiosity? Is it not better to let ourselves be guided by utility, by our practical and especially moral needs? Don’t we have better things to do than count the number of ladybugs on our planet?
It is clear that the word utility does not have the same meaning for him as it does for businessmen, and following them, most of our contemporaries. He cares little for industrial applications, the marvels of electricity, or the automotive industry, which he rather sees as obstacles to moral progress; for him, utility is only what can make a man better."} \\  ― Henri Poincar\'e, {\it Science et M\'ethode}.
\end{quote}

As we conclude our discussion of Hilbert’s profound contributions to spectral theory, it is fitting to reflect on his personality, intellectual outlook, and unwavering belief in the power of human reason. In  1930, the Society of German Natural Scientists and Physicians invited Hilbert to deliver the keynote address at its annual meeting in Königsberg, where he had spent his formative years,  in recognition of his extraordinary achievements. By then, Hilbert was one of the most celebrated mathematicians of his era, having shaped the course of modern mathematics through his pioneering work in functional analysis, algebra, mathematical physics, and beyond.  
The address had a far-reaching impact. A four-minute excerpt was even broadcast on the radio, offering the public a rare opportunity to hear directly from one of the greatest mathematical minds of the time.\endnote{For further details on Hilbert's radio address, see: J. T. Smith, {\it David Hilbert’s Radio Address}, along with the accompanying references.}

\medskip 

Rather than offering a conventional reflection on his career, Hilbert used this platform to issue a  direct challenge to the prevailing philosophical currents, particularly those that emphasized the inherent limitations of human knowledge. With his characteristic  sharpness, wit, and unwavering confidence, he delivered a powerful  rebuttal at the conclusion of his speech. Emil du Bois-Reymond had famously declared ``Ignoramus et ignorabimus" (``We do not know and we shall not know") in his 1872 keynote address at the meeting of the Society of German Natural Scientists and Physicians, arguing for fundamental limits to scientific inquiry.

\medskip

Hilbert’s closing words were a deliberate and direct response to this assertion. More than anything, his speech should be seen as a passionate plea for  optimism and courage in the pursuit of truth. 
Hilbert’s final words from that speech—an emphatic  declaration of faith in the boundless potential of mathematics and science—have since been inscribed on his tombstone in Göttingen, where they serve as his  eternal epitaph. They stand as a testament to his lifelong conviction that no problem, no matter how complex, is beyond the reach of human understanding.

\begin{quotation}
\noindent {\it ``The instrument that mediates between theory and practice, between thought and observation, is mathematics; it builds the connecting bridge and makes it stronger and stronger. Thus it happens that our entire present-day culture, insofar as it rests on intellectual insight into and harnessing of nature, is founded on mathematics. Already, GALILEO said: Only he can understand nature who has learned the language and signs by which it speaks to us; but this language is mathematics and its signs are mathematical figures. KANT declared, “I maintain that in each particular natural science there is only as much true science as there is mathematics.” In fact, we do not master a theory in natural science until we have extracted its mathematical kernel and laid it completely bare. Without mathematics today’s astronomy and physics would be impossible; in their theoretical parts, these sciences unfold directly into mathematics. These, like numerous other applications, give mathematics whatever authority it enjoys with the general public.

\medskip 

\noindent Nevertheless, all mathematicians have refused to let applications serve as the standard of value for mathematics. GAUSS spoke of the magical attraction that made number theory the favorite science for the first mathematicians, not to mention its inexhaustible richness, in which it so far surpasses all other parts of mathematics. KRONECKER compared number theorists with the Lotus Eaters, who, once they had sampled that delicacy, could never do without it.

\medskip

\noindent The great mathematician POINCAR\'{E} once turned with striking sharpness against TOLSTOY, who had declared that the demand `science for the sake of science' was foolish. The achievements of industry, for example, would never have seen the light of day if the practitioners had existed alone and if those achievements had not been promoted by disinterested fools.

\medskip 

\noindent The glory  of the human spirit, said the famous K\"onigsberg mathematician JACOBI, is the sole purpose of all science.

\medskip 

\noindent We must not believe those who today prophesy the downfall of culture with a philosophical air and superior tone and indulge in ignorabimus. For us there is no such thing as ignorabimus, and in my opinion for natural science there is absolutely no such thing. On the contrary, instead of the foolish ignorabimus, our slogan should be:

\noindent We must  know\\
We shall  know''} \\
---David Hilbert\endnote{{\it 
``Der grosse Mathematiker POINCAR\'{E} wendet sich einmal in auffallender Sch\"arfe gegen TOLSTOI, der erkl\"art hatte, dass die Forderung “die Wissenschaft der Wissenschaft wegen” t\"oricht sei. Die Errungenschaften der Industrie zum Beispiel h\"atten nie das Licht der Welt erblickt, wenn die Praktiker allein existiert hätten und wenn diese Errungenschaften nicht von uninteressierten Toren gef\"ordert worden wären.

\noindent Die Ehre des menschlichen Geistes, so sagte der berühmte K\"onigsberger Mathematiker JACOBI, ist der einzige Zweck aller Wissenschaft.

\noindent Wir d\"urfen nicht denen glauben, die heute mit philosophischer Miene und \"uberlegenem Tone den Kulturuntergang prophezeien und sich in dem Ignorabimus gefallen. F\"ur uns gibt es kein Ignorabimus, und meiner Meinung nach auch f\"ur die Naturwissenschaft \"uberhaupt nicht. Statt des t\"orichten Ignorabimus heisse im Gegenteil unsere Losung:

\noindent Wir m\"ussen wissen,\\
Wir werden wissen''}}
\end{quotation}

  \begin{figure}[H]
\begin{center}
\includegraphics[scale=0.3]{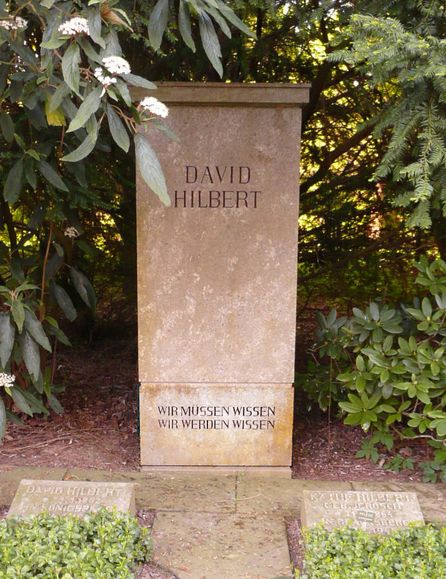}
\end{center}
\caption{Hilbert's gravestone in G\"{o}ttingen with the epitaph ``Wir m\"ussen wissen. Wir werden wissen'' (We must know. We shall know).}
\end{figure}
In 1930, in Königsberg, the day before Hilbert's address, a young Austrian mathematician,  Kurt G\"{o}del (1906-1978),  announced a groundbreaking discovery in mathematical logic, the first of his Incompleteness Theorems, which he published in 1931.\endnote{K. Gödel, ``Über formal unentscheidbare Sätze der Principia Mathematica und verwandter Systeme, I", Monatshefte für Mathematik und Physik 38 (1931), 173-198.  English translation: ``On Formally Undecidable Propositions of Principia Mathematica and Related Systems." }  
He showed  that  in any consistent formal system capable of basic arithmetic, there exist true statements about numbers that cannot be proven using the system's own rules.
This occurs because such systems can express ``self-referential" sentences that essentially claim, ``This statement cannot be proven within this system."
This result of G\"{o}del had a significant impact on Hilbert's formalist program and, in a way, demonstrated the existence of ``ignorabimus" after all!  Nevertheless, Hilbert’s defiant stance---{\it we must know, we shall know}---retains its power even today as a moral imperative, urging the scientific community to choose hope and persistent inquiry over resignation.\endnote{Reflecting on Hilbert's formalist program and the idea of Proof in mathematics, Paul Cohen had this to say: ``{\it Hilbert wished to secure mathematics from the attacks of
intuitionists and others, and therefore proposed as a minimal program to prove
that formalized mathematics was consistent. No doubt this appeared at the time
to be a reasonable goal, and one could even have hoped that the consistency
proof might be done within elementary combinatorial mathematics (from this
point of view mathematics could be construed as a combinatorial game). An
accompanying idea was more daring, namely that such a combinatorial analysis
might even result in a decision procedure, i.e. a method of deciding whether a
given statement could be proved or not, or, even more ambitiously, for deciding
the truth value of the statement in question.

This hope was of course shattered by the G\"{o}del Incompleteness Theorem,
which asserts that no reasonably complex system can prove its own consistency,
unless it is inconsistent, in which case everything is provable and the system is
useless. My main thesis here, which I shall discuss at the end of my lecture, is
that the premise of the Hilbert program is more profoundly untrue. I claim that
mathematics can prove only an incredibly small proportion of all true
statements. But for now I discuss some technical issues in Proof Theory.}''  P. J. Cohen, Skolem and pessimism about proof in mathematics. Philosophical Transactions of the
Royal Society A: Mathematical, Physical and Engineering Sciences 363 (2005), 2407-2418.}

\medskip 

Long before his radio address, in 1900 Hilbert gave a speech at the second International Congress of Mathematicians in Paris with the title ``Mathematical Problems.'' The 
38-year-old Hilbert had listed 23 problems in the printed version of his address (ten in the lecture itself), problems which he deemed essential for the future of mathematics.  Hilbert’s speech began with a grand, visionary question reflecting his deep belief in the
inexhaustibility of mathematical progress:
\begin{quote}
{\it ``Who of us would not be glad to lift the veil behind which the future lies hidden; to cast a glance at the next advances of our science and at the secrets of its development during future centuries? What particular goals will there be toward which the leading mathematical spirits of coming generations will strive? What new methods and new facts in the wide and rich field of mathematical thought will the new centuries disclose?”}\endnote{Original German:  ``Wer von uns würde nicht gern den Schleier lüften, unter dem die Zukunft verborgen liegt, um einen Blick zu werfen auf die bevorstehenden Fortschritte unsrer Wissenschaft und in die Geheimnisse ihrer Entwickelung während der künftigen Jahrhunderte! Welche besonderen Ziele werden es sein, denen die führenden mathematischen Geister der kommenden Geschlechter nachstreben? welche neuen Methoden und neuen Thatsachen werden die neuen Jahrhunderte entdecken -- auf dem weiten und reichen Felde mathematischen Denkens?"} 
\end{quote}
This  dramatic and almost prophetic introduction set the tone for his lecture, emphasizing  mathematics as an evolving and boundless endeavor, where each solved problem leads to deeper mysteries. Hilbert’s  optimistic and commanding style inspired generations of mathematicians, reinforcing his belief in the  solvability of all mathematical problems through human ingenuity.
\medskip 

Reflecting on Hilbert’s character and spirit,  Hermann Weyl, who was both his student and a close acquaintance, wrote in his obituary and review of Hilbert’s mathematical work:\endnote{H. Weyl, David Hilbert and his mathematical work. Bull. Amer. Math. Soc. 50 (1944), 612-654.}

\begin{quotation}

\noindent {\it ``Hilbert was singularly free from national and racial prejudices; in
all public questions, be they political, social or spiritual, he stood
forever on the side of freedom, frequently in isolated opposition
against the compact majority of his environment. He kept his head
clear and was not afraid to swim against the current, even amidst
the violent passions aroused by the first world war that swept so
many other scientists off their feet. It was not mere chance that when
the Nazis `purged' the German universities in 1933 their hand fell
most heavily on the Hilbert school and that Hilbert's most intimate
collaborators left Germany either voluntarily or under the pressure
of Nazi persecution. He himself was too old, and stayed behind; but
the years after 1933 became for him years of ever deepening tragic
loneliness.''}
\end{quotation}

\section{Weyl's asymptotic law}

\label{WeylAsymptotic}

In the late 18th century, Erasmus Darwin, in his book {\it Zoonomia}, reported an extraordinary case of human echolocation: 

\begin{quote}
{\it ``The late blind Justice Fielding walked for the first time into my room, 
when he once visited me, and after speaking a few words said, `This room 
is about 22 feet long, 18 wide, and 12 high'; all which he guessed by the 
ear with great accuracy.''}\endnote{Erasmus Darwin, \textit{Zoonomia}, vol. 2 (1796), 
as quoted in Lord Rayleigh, \textit{The Theory of Sound}, vol. 2 (London: Macmillan, 1896), 72. 
See also: W. Arendt, R. Nittka, W. Peter, and F. Steiner, ``Weyl’s Law: Spectral Properties 
of the Laplacian in Mathematics and Physics,'' in \textit{Mathematical Analysis of Evolution,  Information, and Complexity}, ed. Wolfgang Arendt and Wolfgang P. Schleich (Wiley-VCH, 2009).} 
\end{quote}

  From 24 to 29 October 1910 the celebrated theoretical physicist  Hendrik Antoon Lorentz (1853-1928)  gave a series of lectures in G\"{o}ttingen  under the title  ``Old and new problems
of physics.'' Hermann Weyl and David Hilbert were in attendance.   Weyl had just received his PhD under Hilbert in 1908  with a thesis on singular integral equations. Lorentz in particular  mentioned attempts to derive Planck's radiation formula in a mathematically satisfactory way and  posed a conjecture for the mathematicians present at the talk. The same  conjecture  had  also been raised  by Sommerfeld  a month  earlier. 

\medskip

    Let us    give a bit of background to Lorentz's motivation for his conjecture.  As    we saw earlier in this book,  leading  physicists  like Einstein and Lorentz were not happy with Planck's derivation of his radiation law. We saw that there were  two issues with this derivation. The first was a more serious conceptual issue: Planck's counting of energy elements lacked a justification. This issue was only resolved in 1924 by the Indian physicist Satyendra Nath Bose, who suggested the right quantum statistics for photons as indistinguishable particles. And then there was a  more mathematical issue that had to do with the fact that one really did not know the shape of the cavity in a  blackbody.  Rayleigh and Jeans, whose classical count Debye used in 1910 to derive Planck's law, had assumed that  it was a cube,  which made an explicit computation of overtones a simple task.  Lorentz  felt that it would be desirable to derive the blackbody radiation formula for all geometries.  For this idea to  work it would be important to relate the volume of the cavity to high overtones of its vibrations. In other words the question was:
    \begin{quotation}
    \begin{center}{\it Can one hear the volume of a cavity?}
    \end{center}
    \end{quotation}

    That is how  Lorentz came up  with his   conjecture and suggested it to one of  his students  as a  PhD thesis topic. Since Planck's radiation formula was experimentally validated beyond  doubt, Lorentz was sure that the eigenvalue estimates that were originally derived  for box-shaped cavities  should be true for cavities of general shape.   Thus it was a problem in the theory of radiation,  and not the theory of sound or vibrations of a membrane,  that prompted Lorentz to pose his conjecture.

\medskip

The idea underlying Lorentz's conjecture had been recognized for a long time, as evidenced by the passage of Erasmus Darwin quoted, after Lord Rayleigh, at the beginning of this section. Larger objects tend to vibrate with smaller frequencies. A longer string vibrates with a lower pitch than a short one, etc. 
According to a story, perhaps apocryphal, Hilbert  was not very optimistic about  seeing  a  solution to Lorentz's  conjecture   in his lifetime!  His bright student and fresh graduate Hermann Weyl,  however,  settled this  conjecture  within a few months  and announced a proof in February 1911! 
All he needed was Hilbert's theory of integral equations and spectral theory of compact operators developed by Hilbert and his students in 1902-1912.
Weyl's result clearly showed  that a knowledge of the spectrum, even in an asymptotic sense, is enough to determine the area of a  planar domain and also its dimension. Lorentz was in fact interested in three-dimensional domains and the relation between volume and spectrum. Weyl's proof in fact works for  all Euclidean domains as we recall below.

\medskip 

Thus was born the subject of 
{\it spectral geometry}  as a mathematical discipline. 
 This  connection between spectrum and geometry is  remarkable,  since even today  the explicit form of the spectrum is only known for a few domains, like rectangles, disks (in terms of the zeros of Bessel functions), and certain triangles. Nevertheless there is a universal law that governs the asymptotic growth of eigenvalues for all domains.

\medskip

In a footnote in his second paper on the subject  Weyl wrote:  
\begin{quote}
{\it ``Lorentz has stated the theorem proven here in \S~6 as a plausible conjecture on physical grounds. The simplest cases, for which the proof can be achieved by a direct computation of the eigenvalues, are treated in the Leiden dissertation of Fr\"aulein Reudler.''}  
\end{quote}
As Weyl relates,  Johanna Reudler had already verified  that the
 asymptotic number of modes depends only on the volume for three special geometries:  the parallelepiped, the sphere, and the cylinder. These are among the very few geometries where eigenvalues and eigenfunctions  can be computed explicitly and hence one can verify the conjecture directly. In the general case, which is the one considered by Weyl, totally new  ideas had to be brought in, in order to prove  the conjectural relation between spectrum and volume.

\medskip 

So now let us get a bit more mathematical.  In its simplest form  the conjecture of Lorentz   can be formulated as follows. Consider a bounded  domain $\Omega$    with a regular enough  boundary in the Euclidean space $\mathbb{R}^n$ and let 
$$\Delta = -  \sum_{i=1}^n\frac{\partial^2}{\partial x_i^2}$$
denote the Laplace  operator.  Let us recall that  the {\it Helmholtz equation} for $\Omega$ is the boundary value problem 
$$\Delta u = \lambda u, \quad \quad u\neq 0,$$
where $u$ satisfies the  {\it Dirichlet boundary condition.}  That is, $u$ vanishes  on the boundary of $\Omega$.   There are other types of boundary conditions  that are also physically relevant, but, to be concrete,  we shall mostly focus on Dirichlet boundary conditions. 
        As we saw earlier in this chapter,  it was  a remarkable  achievement of Hilbert and his school of functional analysis  that the above problem has a  solution only for a discrete set of non-negative eigenvalues  that approach  infinity, 
$$ 0 <\lambda_1 \leq \lambda_2 \leq \cdots \to \infty.$$
This set of numbers, counting multiplicities,  forms  the {\it Laplace spectrum}  of the domain $\Omega$:
$$ \Spec (\Omega) = \{ \lambda_1,   \lambda_2,   \cdots \}.$$  
For each eigenvalue $\lambda$, the corresponding function $u$ is called  an {\it eigenfunction}.  It is also known that each eigenvalue $\lambda$ has  {\it finite multiplicity} and the  eigenfunctions can be chosen so as to  form an orthonormal basis for  the Hilbert space $L^2 (\Omega)$.  All these definitions and results can be extended to closed Riemannian manifolds where now the Laplacian  $\Delta$ depends on the choice of the metric, and where the spectrum now starts at $\lambda_0=0$, the constants being eigenfunctions. 

\medskip 
 
  \begin{figure}[H]
\begin{center}
\includegraphics[scale=0.3]{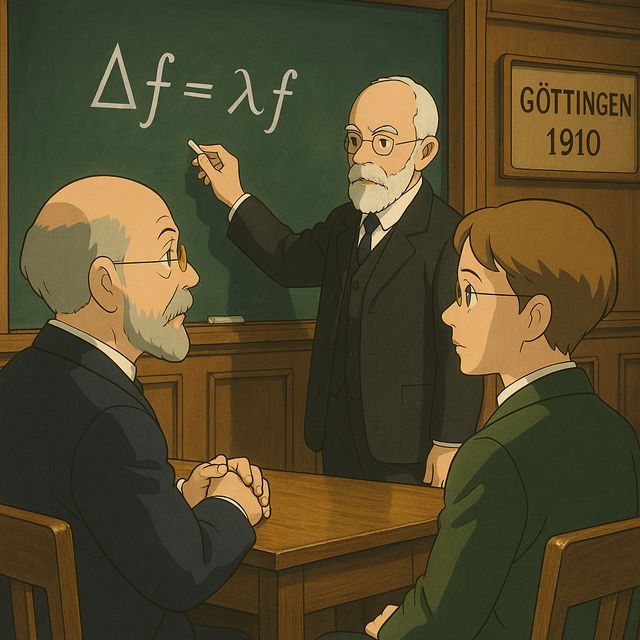}
\end{center}
\caption{An imagined moment in Göttingen, 1910: during his Wolfskehl lectures, Hendrik Lorentz challenges mathematicians to prove  a  deep relation between spectrum and geometry, while David Hilbert and the young Hermann Weyl listen intently.}
\end{figure}

\medskip 
So  to a bounded domain, we can attach an infinite sequence of numbers. One can now ask many questions of course: what sequences can arise? Nobody knows the  answer!   What can we learn about the shape of $\Omega$  from its spectrum? We don't  have a full answer, but  we know something. It is here that the conjecture of Lorentz finds its proper place. He conjectured that the volume of $\Omega$ can somehow be related to its spectrum. In fact  something even less than the full spectrum would be enough. Just knowing large values of the spectrum, more precisely their growth rate,  suffices to find the volume and dimension of the domain. Put another way, we say we can hear the volume of a membrane, or a general domain. Now the spectrum of an $n$-dimensional box can be readily calculated (see below) and this shows that the following conjecture is reasonable: 

 \begin{equation} N (\lambda)\sim \frac{\omega_n \operatorname{vol} (\Omega)}{(2\pi)^n} \lambda^{\frac{n}{2}}\quad \quad \lambda\to \infty, \label{w1}
 \end{equation}
where $\omega_n$ is the volume of the unit ball in $\mathbb{R}^n$. 
Here  the 
{\it eigenvalue counting function} $N(\lambda),$ defined as 
\begin{equation} N(\lambda)= \#\{\lambda_i \leq \lambda\},  \label{w2}
\end{equation}
counts  the number of eigenvalues less than or equal to $\lambda$.  For example, for a planar domain where  $n=2,$ the Lorentz conjecture predicts that 
$$ N (\lambda)\sim \frac{ \text{area} \, (\Omega)}{4\pi} \lambda \quad \quad \lambda\to \infty.$$
Equivalently, the conjecture   can be stated as 
\begin{equation}\lambda_j \sim  \frac{(2\pi)^2}{(\omega_n \operatorname{vol} (\Omega))^{\frac{2}{n}}} \, j^{\frac{2}{n}}  \quad j\to \infty, \label{w4}
\end{equation}
 giving the rate of growth of eigenvalues of an $n$-dimensional domain.  This result and its generalization to closed Riemannian manifolds are  now known as {\it Weyl's asymptotic law}. It    is often paraphrased as:

\begin{quote}
\begin{center}
   {\it One can  hear the volume and dimension of a domain.}
\end{center}
    \end{quote}
    
Before we give some examples, let us note that \eqref{w4} shows that as we go to  higher  dimensions the rate of growth of eigenvalues  decreases.   We also note that  the right-hand side of  \eqref{w4} makes sense for any positive real number $n$. This  suggests that for zero-dimensional spaces we should expect the eigenvalues to grow faster than any polynomial. We shall see that  in fact for a quantum sphere which is a zero-dimensional noncommutative manifold the eigenvalues grow  exponentially.

\medskip

Let us give  some examples of Weyl's law now. The simplest example is of course a violin string of length $L$ whose normal modes and eigenfrequencies  we saw earlier in this chapter:
$$u_j(x) = \sin \frac{\pi j x}{L}, \quad \quad \lambda_j = \frac{\pi^2 }{L^2} \, j^2, \quad j=1, 2, 3, \cdots;$$
we see that the frequencies $\nu_j = \sqrt{\lambda_j}$ grow linearly and the bigger $L$ is, the lower is the pitch. Since $\omega_1= 2$, this verifies Weyl's law \eqref{w4}. 

 \medskip 
 
  For our next example, let us look at a 3-dimensional box. Then a similar calculation shows that its Laplace spectrum is given by
$$ \lambda = \pi^2  \left(\frac{k^2}{a^2} + \frac{l^2}{b^2} + \frac{m^2}{c^2}\right),$$ 
where $a, b, c$ are box sizes and $k, l, m$ are arbitrary positive integers. Note that $N(\lambda)$ is the number of lattice points with positive integer coordinates that are inside an ellipsoid with semiaxes 
$\pi^{-1} a \sqrt{\lambda}, \pi^{-1} b \sqrt{\lambda}, \pi^{-1} c \sqrt{\lambda} $  and a volume which we denote by  $V_E$.  A simple estimate then shows that 
the ratio $8N(\lambda)/V_E$ approaches 1 as $\lambda \to \infty. $ Now since $V_E= \frac{4\pi}{3} \pi^{-3} \lambda^{3/2} abc$  and the volume of a 3-dimensional unit ball  is $\omega_3 =  \frac{4\pi} {3} $, we obtain   Weyl's asymptotic  law \eqref{w1} for a 3-dimensional box. A similar calculation works for boxes in any dimension.

\medskip

 For our last example, let us consider the Laplace spectrum of round spheres  $S^n$.    For $n=2$ the distinct eigenvalues are given by  
 $$ \lambda_k = k (k+1)\quad \quad k=0, 1, \cdots,$$
 where the multiplicity of $\lambda_k$ is $2k+1$. The eigenfunctions  for the first nonzero eigenvalue,  $\lambda_1 =2,$ are the restrictions of the  three coordinate functions $x_1, x_2, x_3$ to $S^2$.  As an interesting exercise the  reader can try to verify   Weyl's asymptotic law \eqref{w1} for this example. In general the Laplace spectrum of  the $n$-dimensional round sphere $S^n$ is given by 
$$ \lambda_k = k (k+n-1)\quad \quad k=0, 1, \cdots,$$
 where $\lambda_k$ has multiplicity     $ m_k = {n+k  \choose k} - {n+k -2 \choose k-2},  $  the dimension of the space of $k$-{\it spherical harmonics} on $S^n$.  Weyl's law in this case reduces to 
$$N(\lambda) \sim \frac{2}{n!} \, \lambda^{n/2}, \qquad (\lambda \to \infty). $$
In fact by rather elementary means one can prove a sharper estimate in this case:
 $$ N(\lambda)  =  \frac{2}{n!} \, \lambda^{n/2} + O\!\big(\lambda^{(n-1)/2}\big).$$

\medskip

In one of his proofs (Weyl actually gave two proofs), Weyl employed the method now known as \emph{Dirichlet-Neumann bracketing}, combined with a careful domain decomposition. The idea is to cover the bounded domain $\Omega \subset \mathbb{R}^n$ with a grid of small cubes. By imposing Dirichlet boundary conditions on the faces of each cube, one forces the eigenvalues of the Laplacian upward, yielding a lower bound for the counting function $N(\lambda)$. Conversely, imposing Neumann conditions lowers the eigenvalues, giving an upper bound for $N(\lambda)$. On each cube, the Laplacian spectrum can be computed explicitly, as its eigenfunctions are products of 1D sine or cosine functions, and hence the counting function for each cube can be evaluated exactly. Summing over all cubes gives an approximation to $N(\lambda)$; the only discrepancy between the upper and lower bounds comes from cubes intersecting the boundary of $\Omega$, and this contribution becomes negligible when one lets $\lambda \to \infty$ and then the size of the cubes go to zero. Taking these limits shows that both the Dirichlet and Neumann bounds have the same leading term,
\[
N(\lambda) \sim \frac{\omega_n}{(2\pi)^n} \, \mathrm{vol}(\Omega) \, \lambda^{n/2},
\]
with an $o(\lambda^{n/2})$ error, thereby establishing the asymptotic law.

\medskip 

\medskip

The next major breakthrough in  spectral geometry started with the work of Minakshisundaram and Pleijel in 1949.\endnote{S. Minakshisundaram and \AA. Pleijel, {\it Some properties of the eigenfunctions of the Laplace-operator on Riemannian manifolds.} Canadian Journal of Mathematics 1 (1949), 242-256.} To extend Weyl's asymptotic law to closed Riemannian manifolds, they  introduced two major ideas in spectral geometry which  proved essential for the further development of the subject. First of all, for a closed Riemannian manifold they introduced a generalization of the Riemann zeta function, called the {\it spectral zeta function},  and they also introduced the heat equation techniques  and {\it heat asymptotics} for such manifolds. They established an asymptotic expansion for the heat kernel and calculated its leading term. This enabled them to extend Weyl's law to Riemannian manifolds. We shall follow these developments in a later section in  more detail. 
\medskip 

Weyl’s asymptotic law describes the leading behavior of the eigenvalues of the Laplace-Beltrami operator on a compact Riemannian manifold, linking spectral properties to the volume of the manifold. A  semiclassical argument, based on the correspondence principle of quantum mechanics, provides an intuitive derivation of this result by counting states in classical phase space.
Let \( (M, g) \) be an \( n \)-dimensional connected compact Riemannian manifold without boundary. The  Laplace-Beltrami operator  \( \Delta_g \) has a discrete spectrum \( 0 = \lambda_0 < \lambda_1 \leq \lambda_2 \leq \cdots \to \infty \), and the eigenvalue counting function
\[
N(\lambda) = \#\{ \lambda_j \leq \lambda \}
\]
satisfies the asymptotic formula:
\[
N(\lambda) \sim \frac{\omega_n}{(2\pi)^n} \operatorname{vol}(M) \lambda^{n/2}, \quad \text{as } \lambda \to \infty,
\]
where 
     \( \operatorname{vol}(M) \) is the Riemannian volume of \( M \), and 
    \( \omega_n \) is the volume of the unit ball in \( \mathbb{R}^n \), given by 
    $ \omega_n = \frac{\pi^{n/2}}{\Gamma(n/2+1)}.$
    
\medskip 

 The Laplace operator \( \Delta_g \) plays the role of the  Hamiltonian  for a free quantum particle moving on \( M \). We shall assume that $\hbar=1$ and $2m=1$. This is harmless.   The energy levels of this system correspond to the eigenvalues \( \lambda_j \). According to the  {\it correspondence principle}, high-energy quantum states behave classically, suggesting that we should count classical states with energy at most \( \lambda \).
In classical mechanics, the motion of a free particle on \( M \) is described by the Hamiltonian function on the cotangent bundle \( T^*M \):
\[
H(x, p) = |p|_g^2, \quad (x, p) \in T^*M.
\]
The number of quantum states with energy at most \( \lambda \) should be proportional to the  Liouville volume of the region:
\[
\{ (x, p) \in T^*M \mid |p|_g^2 \leq \lambda \}.
\]
Computing this volume,
\[
\int_M \int_{|p|_g^2 \leq \lambda} dp \, dx,
\]
we note that the momentum integral corresponds to the volume of a ball of radius \( \sqrt{\lambda} \) in \( \mathbb{R}^n \):
\[
\int_{|p| \leq \sqrt{\lambda}} dp = \omega_n \lambda^{n/2}.
\]
Thus, the total phase space volume is:
\[
\operatorname{vol}(M) \cdot \omega_n \lambda^{n/2}.
\]
By  {\it semiclassical quantization}, each quantum state occupies a volume of approximately \( (2\pi)^n \) (it would have been \( (2\pi \hbar)^n \)
before fixing $\hbar =1$),
  leading to:
\[
N(\lambda) \approx \frac{1}{(2\pi)^n} \operatorname{vol}(M) \omega_n \lambda^{n/2},
\]
which matches Weyl’s law.

\medskip 

Notice that we can turn around this argument and say that Weyl's law, which is after all a mathematical theorem and can be proved without any appeal to quantum mechanics, justifies the correspondence principle of quantum mechanics  where 
the phase space of a quantum system is discretized in units of 
$ (2\pi\hbar)^n,$
corresponding to the  uncertainty principle:
\[
\Delta x \, \Delta p \sim \hbar.
\]
Each quantum state occupies a phase space volume of approximately:
\[
(2\pi\hbar)^n.
\]
To summarize, Weyl's law provides a useful way to understand the relationship between classical and quantum mechanics  in the process of quantization of classical systems.

 \medskip

    Before we  end this section, it  would be nice to listen to Weyl again, this time a much older man. Nearly 
forty years after his original work on the asymptotic law, he  came back to the  eigenvalue problem  in his Gibbs lecture and said:\footnote{H. Weyl,  {\it Ramifications, old and
new, of the eigenvalue problem.} Bull.
Amer. Math. Soc., 56(2), 115-139, 1950.} 
\begin{quote}
{\it ``But let us
drop this matter now and turn to another subject, that of the
asymptotic distribution of the eigen-frequencies for the two or more-dimensional membrane and for other oscillating continua.    H. A. Lorentz had impressed upon the mathematicians the urgency for physics of a settlement of this question. For a pupil of Hilbert around 1910 it was natural to visualize the question as one concerning integral equations. \dots   The physicist will not be satisfied with a knowledge of the asymptotic behaviour of the eigenvalues alone; that of the eigenfunctions should also be investigated.  \dots I feel that these informations about the proper oscillations of a membrane, valuable as they are, are still very incomplete. I have certain conjectures on what a complete analysis of their asymptotic behaviour should aim at; but since for more than 35 years I have made no serious attempt to prove them, I think I had better keep them to myself.''}
\end{quote}

We are not sure  what Weyl had in mind when he wrote the above words. But let us mention that already in his first papers on  spectral statistics of domains, Weyl had conjectured that the second term in  the expansion of the eigenvalue counting function $N(\lambda)$ is related to the area  of the boundary of the domain   in the form 
\begin{equation} N(\lambda )=(2\pi )^{-n}\lambda ^{n/2}\omega _{n}\operatorname{vol} (\Omega )- {\frac {1}{4}}(2\pi )^{1-n}\omega _{n-1}\lambda ^{(n-1)/2}\operatorname{area} (\partial \Omega )+o(\lambda ^{(n-1)/2}), \label{w3}
\end{equation}
where area simply means $(n-1)$-dimensional volume. 
Ivrii proved \eqref{w3} in 1980 for domains whose periodic billiard trajectories have measure zero; the general case is still open.
 As an instructive example let us consider a square of length $a$. Its spectrum is given by 
 $$ \lambda = \frac{\pi^2}{a^2}  (k^2 + l^2),  \quad \quad k, l = 1, 2, 3, \dots,$$ 
 which shows that $N (\lambda)$ is the number of lattice points with positive integer coordinates inside a circle of radius 
 $r = \frac{a}{\pi}\sqrt{\lambda}$. Now  \eqref{w3} predicts that 
 $$  N (\lambda)  = \frac{a^2}{4 \pi} \lambda -\frac{a}{\pi} \sqrt{\lambda}  + o (\sqrt{\lambda}). $$
 Write $\mathcal{L}(r)=\pi r^2+E(r)$, where $\mathcal{L}(r)$ counts the lattice points in the disk of radius $r$.  Gauss had found an upper bound for the error term in the form    $ |E(r)| \leq 2 \sqrt{2} \pi r$ for $r\geq1$, which is closely related to the expansion  above for $N(\lambda)$.  It is conjectured that  $| E(r)|  =  O(r^{\frac{1}{2} + \epsilon})$ for any $\epsilon >0.$

\medskip  

  \begin{figure}[H]
\begin{center}
\includegraphics[scale=0.2]{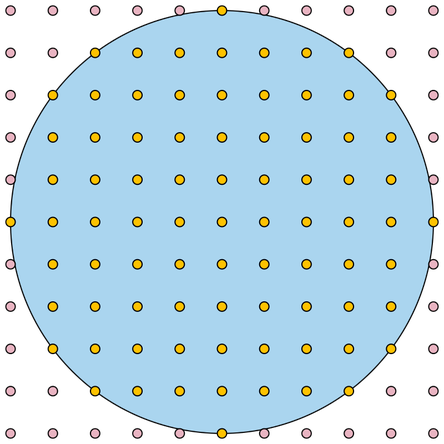}
\end{center}
\caption{Gauss circle problem: to find the asymptotics  of the number of integer lattice points inside a circle of radius $r$  for large values of $r$. }
\end{figure}

 In the next section we shall give a quick account of some of the results and techniques relating geometry and the spectrum  that  constitute  the mathematical  discipline of {\it spectral geometry}.  

\medskip

 \section{The music of shape and the shape of music}

\label{musicshape}
 \begin{quotation}
 \noindent  {\it ``Assume that for each $n$ the eigenvalue  $\lambda_n$ for $\Omega_1$  is equal to the eigenvalue $\mu_n$  for $\Omega_2.$  Question: Are the regions  $\Omega_1$  and $\Omega_2$   congruent in the sense of Euclidean
geometry?

I first heard the problem posed this way some ten years ago from Professor
Bochner. Much more recently, when I mentioned it to Professor Bers, he said,
almost at once: `You mean, if you had perfect pitch could you find the shape
of a drum.'"}\\
― Mark  Kac, {\it Can One Hear the Shape of a Drum?}\endnote{
 The American Mathematical Monthly, Vol. 73, No. 4, Part 2, Apr.,
1966, pp. 1-23}
\end{quotation}

{\it Spectral geometry}, as its name suggests,   is the    mathematical discipline that relates the {\it shape of things}, that is, their geometry,  to their {\it spectra}. Its two major questions, the {\it direct} and the {\it inverse} spectral problems,  are the two questions  that, as we saw in Section \ref{BellTolls},  were already   formulated by Sir Arthur Schuster  in his 1882 visionary essay on spectroscopy:

\begin{quotation}
\noindent {\it ``To find out the different tunes sent out by a vibrating system is a problem which may or may not be solvable in certain special cases, but it would baffle the most skilful mathematician to solve the inverse problem and to find out the shape of a bell by means of the sounds which it is capable 
of sending out."}  \\
--- Arthur Schuster, 1882\endnote{ A. Schuster, {\it The Genesis of Spectra}, Report of the Fifty-Second Meeting of the British Association for the Advancement of Science (Southampton, 1882), 120-121.}
\end{quotation}

The underlying idea is, of course, quite ancient. A rough awareness of the connection between the size of an object and its vibrational frequencies was already present in antiquity. As mentioned earlier, Lord Rayleigh, in volume II of his book {\it The Theory of Sound} (1878), observes:

\begin{quotation} \noindent \emph{``Some of the natural notes of the air contained within a room may generally be detected on singing the scale. Probably it is somewhat in this way that blind people are able to estimate the size of rooms.''}\endnote{Quoted in:  W. Arendt, R. Nittka, W. Peter, and F.  Steiner, ``Weyl’s Law: Spectral Properties
of the Laplacian in Mathematics and Physics,'' in \textit{Mathematical Analysis of Evolution, Information, and Complexity}, ed. Wolfgang Arendt and Wolfgang P. Schleich (Wiley-VCH, 2009).}
\end{quotation}

\vskip 0.7cm

\begin{center}
\centering
\includegraphics[scale=8]{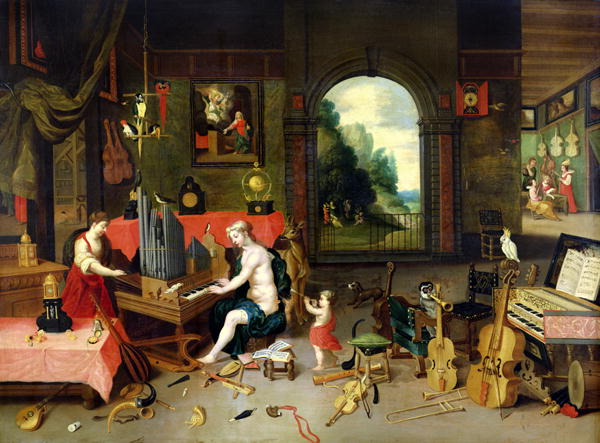}\\
\smallskip 
\smallskip
Allegory of Hearing, Jan van Kessel the Elder
 
\end{center}

In this section on spectral geometry, we take a broad view of the meaning of ``shape" and ``spectrum." When we refer to ``shape," we have in mind the geometry of various objects such as Riemannian manifolds, metric graphs, fractals, and, later on,  noncommutative spectral shapes, among others. On the other hand, by ``spectrum,''   we mean the spectrum of the corresponding Laplace or Dirac operators attached to these objects. Starting with Weyl's law on the asymptotic distribution of eigenvalues of Laplacians, spectral geometry has become a fundamental area of research, and 
over the years, it  has grown into a vast mathematical subject with connections to many areas of mathematics and physics. The subject was initially partly motivated by theories of sound and heat, but it has expanded beyond that to include quantum mechanics and a desire to see classical physics laws as a limit of laws of quantum physics, which is known as the correspondence principle. Additionally, Bohr-Sommerfeld quantization rules and semiclassical approximations are closely related topics.

\medskip 

To be more  specific, we shall focus on closed Riemannian manifolds for now.
 Let $ M$  be a connected closed Riemannian manifold and let $\Delta$ denote its  {\it Laplacian} acting on smooth functions
on $M$.  Using methods similar to those used for bounded domains in Euclidean spaces, one can  show that the eigenvalue  problem
$$ \Delta \varphi  =\lambda \varphi$$
has a discrete set of solutions
$$ 0 = \lambda_0 < \lambda_1 \leq \lambda_2 \leq \cdots \to \infty.$$
We call the set $\{\lambda_0, \lambda_1, \dots \}$ the Laplace spectrum of the manifold $M.$ One can choose an orthonormal basis of $L^2 (M)$ consisting of eigenfunctions
$\varphi_i, i=0, 1, 2, \cdots.$

\medskip

Riemannian manifolds $M_1$ and $M_2$ are called {\it  isometric} if there is a smooth bijective map $f:M_1 \to M_2$ which preserves the metric.  They are called {\it isospectral} if they have the same spectrum.  The fact that the  spectrum  is an isometry invariant, i.e.,  isometric manifolds have the same spectrum, counting multiplicities,   is fairly obvious.  Thus the  first question is

 \begin{quotation}
\begin{center}{\it Are isospectral manifolds isometric? }
\end{center}
\end{quotation}

      This question was formulated in 1966 by  the Polish-American mathematician  Mark  Kac   for two-dimensional planar domains  as\endnote{Mark Kac, {\it Can One Hear the Shape of a Drum?}
 The American Mathematical Monthly, Vol. 73, No. 4, Part 2, Apr.,
1966, pp. 1-23} 
       \begin{quotation}
\begin{center}{\it Can one hear the shape of a drum?}
\end{center}
\end{quotation}

It is noteworthy that prior to John Milnor's 1964 paper, no one had been able to  show  that the answer to the first question posed above is
in general   negative. Milnor's work, which drew on the findings of the German number theorist Ernst Witt, demonstrated the existence of 16-dimensional flat tori that are isospectral but not isometric. We will outline the key elements of this proof later in this chapter, in Section~\ref{MilnorTori}. However, 16-dimensional manifolds are not particularly drum-like, so after Milnor's paper, the race was on to find counterexamples with lower dimensions, ideally as low as 2. Two major breakthroughs in this endeavor were achieved  in 1985 by the Japanese mathematician Toshikazu Sunada\endnote{
T. Sunada, {\it Riemannian coverings and isospectral manifolds.} Ann. of Math.
121 (1): 169-186, 1985.
} and later in 1992 by the team  of Gordon-Webb-Wolpert.\endnote{ C. Gordon, D. Webb, and S. Wolpert, {\it Isospectral plane domains and surfaces via Riemannian orbifolds.} Inventiones mathematicae 110 (1): 1-22, 1992. See also their article
{\it One Cannot Hear the Shape of a Drum.} Bulletin of the American Mathematical Society 27 (1): 134-138, 1992.
} Let us provide a brief explanation of these achievements. 

\medskip

It had been established for some time that there exist non-isomorphic number fields with identical Dedekind zeta functions. Building on this insight, Sunada developed a general approach for generating isospectral but non-isometric manifolds. Another significant advancement occurred when Gordon, Webb, and Wolpert successfully constructed non-congruent planar isospectral domains with piecewise linear boundaries.
 It is worth noting that it remains an open question whether isospectral but not isometric planar domains with smooth boundaries exist. Also, it is not known if a counterexample with a convex polygonal domain  exists.

  \begin{figure}[H]
\begin{center}
\includegraphics[scale=0.9]{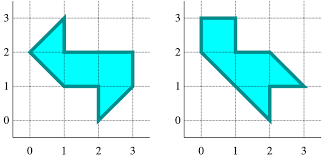}
\end{center}
\caption{Isospectral but non-isometric domains (Wikipedia)}
\end{figure}

The construction relies on  Sunada's theorem,  which provides a  group-theoretic method  to construct isospectral but non-congruent spaces.
The theorem is as follows.  Let \( G \) be a finite group acting by isometries  on a compact Riemannian manifold  \( X \) with at most finitely many 
fixed points, and let \( H_1, H_2 \) be two {\it almost conjugate subgroups} of \( G \) in the sense that any conjugacy class of $G$ intersects $H_1$ and $H_2$ in equal numbers. Assume $H_1$ and $H_2$ act freely on $X$. 
Then the quotient spaces \( X/H_1 \) and \( X/H_2 \) are  isospectral. Thus  the Laplace spectra of \( X/H_1 \) and \( X/H_2 \) match, but the spaces may not be isometric. Notice that  if the subgroups are conjugate then the quotient manifolds are isometric.

\medskip 

In any case, 
knowing that the answer to our  first question is negative, we can refine the question and ask 

\begin{quotation}
\begin{center}{\it How much of the geometry  and topology of a Riemannian manifold    can be recovered from its Laplace spectrum?}
\end{center}
\end{quotation}

It  is known  that, in addition to dimension and volume, the {\it total scalar curvature} of a closed Riemannian manifold and, for surfaces, the {\it Euler characteristic} are spectral invariants. Moreover, an infinite  sequence of  spectral invariants, referred to as {\it DeWitt-Gilkey-Seeley coefficients}, can be defined to further provide insights about the manifold's geometry.\endnote{P. Gilkey.    {\it Invariance theory, the heat equation, and the Atiyah-Singer index theorem.} 2nd ed., CRC Press, Boca Raton, 1995.} We shall elaborate on this result a bit later in this chapter. 

\section{Isospectral correspondences} 
In this section on the music of shapes, we shall concentrate on a well-known example of isospectral planar domains, as described by Chapman,\footnote{S.~J. Chapman, ``Drums that sound the same,'' \emph{The American Mathematical Monthly}, \textbf{102} (1995), no.~2, 124-138.} and try to answer two simple questions.
\begin{enumerate}
\item What is the geometric relation between these two isospectral planar domains?
\item What in musical terms allows one to distinguish the two  domains? 
\end{enumerate}
  Concerning the first question, we shall see that, even though the two domains are not isometric, there exists a geometric correspondence between the two domains. The analysis of this example should allow us to understand or guess the general notion of isometric correspondence. This will  also  allow us to illustrate the general notion of {\it correspondence}  in mathematics. 

\medskip 
  
 For the second question, note first that  it is in a way obvious geometrically that the two domains are not isometric  by looking at the succession of angles when one goes around the boundary. The question is to understand, when one is given  the scale, that is,  the spectrum, what is missing at the musical level in order to distinguish the two shapes. For that second question we shall work with a simpler example of isospectral planar domains also given in Chapman's paper. 

\medskip 

%\begin{center}\centering\includegraphics[scale=0.25]{chapman-corr.png}\\ \smallskip \end{center}

We shall provide a detailed account of the geometric structure underlying the isospectrality of the two polygonal domains $X$ and $Y$ described in the paper by Chapman\footnote{See again Chapman, \emph{loc.\ cit.}}.  This structure is rooted in the notion of an  \emph{isometric correspondence} between geometric spaces, a concept that generalizes that of an isometry.

\subsection*{Correspondences} Instead of considering  maps from one space to another, we consider correspondences, which, at first glance, may be thought of as generalizations of graphs of maps: rather than being given by a map $f : X \to Y$, a correspondence is initially represented by a subset of the product $X \times Y$.

\medskip 

To increase flexibility and generality, however, it is often preferable not to work directly with such subsets, but instead to introduce an auxiliary space $Z$, equipped with maps to both $X$ and $Y$. Let \( X \) and \( Y \) be two spaces, and let \( Z \to X \times Y \) be a map (often $Z$ is a submanifold, a subvariety, or a well-behaved subset of $X\times Y$). Then \( Z \) defines a \emph{correspondence} from \( X \) to \( Y \) via the diagram:

\[
\begin{array}{ccc}
 & Z & \\
\pi \swarrow & & \searrow \psi \\
X & & Y
\end{array}
\]
The image $\vert Z
\vert $ of $Z$ in $X \times Y$, called the support of the correspondence, then encodes the geometric relationship between the two spaces. This idea of replacing maps by correspondences mediated through a third space has appeared in many different contexts in mathematics. The notion of correspondence between algebraic varieties, particularly algebraic curves and surfaces, has deep antecedents in the work of Italian algebraic geometers of the late 19th and early 20th centuries\endnote{At the turn of the 20th century, Castelnuovo and Enriques made extensive use of birational correspondences between algebraic surfaces and curves. Castelnuovo applied them in classifying algebraic surfaces, studying birational invariants, and constructing moduli spaces. Segre used correspondences to analyze families of algebraic curves, formalize notions of projective equivalence and birationality, and study relations between conics, cubics, and higher-dimensional varieties, among them the embedding of products of projective spaces that now bears his name.
Francesco Severi employed correspondences in his work on the Picard variety and algebraic cycles, using them to define algebraic equivalence of divisors and to study their behavior under deformations, with consequences for the Picard group and irregularity of surfaces.}. It plays a central role in André Weil’s proof of the Riemann hypothesis for function fields\footnote{A. Weil, \emph{Sur les courbes algébriques et les variétés qui s'en déduisent}, Actualités Sci. Ind. \textbf{1041}, Hermann, Paris, 1948.},  where the Frobenius correspondence is fundamental.

\medskip 

In algebraic geometry, the language of correspondences is classical, but it has also been extended and adapted to a variety of other settings. For instance, in the theory of operator algebras, correspondences appear as bimodules between factors\footnote{See A. Connes, \emph{Noncommutative Geometry}, Chapter V, Appendix B.}, and in bivariant $K$-theory, they serve as a means of constructing bivariant classes\endnote{A. Connes and G. Skandalis. {\it The longitudinal index theorem for foliations.} Publ. Res. Inst. Math. Sci. Kyoto 20 (1984), 1139-1183.}. The general framework\endnote{
Let \( X \) and \( Y \) be suitable geometric or analytic objects (e.g., schemes, manifolds, topological spaces, or noncommutative spaces), and let \( K \) be a kernel object defined on the product \( X \times Y \) (for example, a function, distribution, sheaf, or cycle).  
The general \emph{integral transform defined by a correspondence} takes the form
\[
T_{K} : \mathcal{F}(X) \longrightarrow \mathcal{F}(Y), \quad 
(T_{K} f)(y) = \int_{x \in X} K(x,y) \, f(x) \, dx,
\]
where \( \mathcal{F}(\cdot) \) is a suitable category of functions, sheaves, or modules.  
Abstractly, if a correspondence is given by
\[
X \xleftarrow{p_{1}} Z \xrightarrow{p_{2}} Y,
\]
then, in a categorical setting, the transform is expressed as
\[
T_{Z} = (p_{2})_{*} \circ p_{1}^{*},
\]
with the meaning of \((\cdot)_{*}\) and \((\cdot)^{*}\) depending on the category (e.g., pushforward/pullback in sheaf theory, integration along the fibers/pullback in analysis).

\medskip 

\noindent The idea of an integral transform via a correspondence has deep historical roots:  
the Fourier transform can be seen as arising from the correspondence \((x,\xi) \in \mathbb{R}^n \times \mathbb{R}^n\) given by the oscillatory kernel \(e^{2\pi i x \cdot \xi}\);  
the Radon transform arises from the incidence correspondence between points and hyperplanes in projective space;  
and in algebraic geometry, the Poincaré bundle on the product of an abelian variety and its dual later became the kernel of the Fourier-Mukai transform.  
This unifying perspective shows how kernels, once interpreted as geometric correspondences, become the bridge between algebraic, analytic, and categorical worlds.} operates by associating to objects on $X$ their counterparts on $Y$ via two operations: first, a pullback from $X$ to $Z$, typically denoted $\pi^*$, where $\pi : Z \to X$ is the relevant projection; and second, a more delicate pushforward $\psi_!$ or wrong-way functoriality map from   $Z$ to $Y$.
\subsection*{Specific example}
\begin{center}
\centering
\includegraphics[scale=0.75]{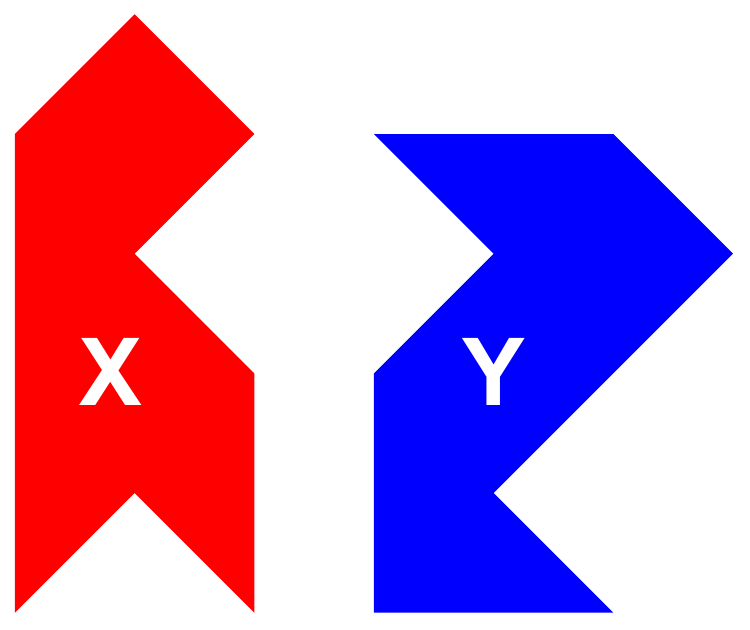}\\
\smallskip 
 \textit{The planar domains $X$ and $Y$}
\end{center}
Our aim will be to apply this formalism to analyze the correspondence between two isospectral polygonal domains in the plane, following the elegant construction and proof given in Chapman’s work\footnote{See  Chapman, \emph{loc.\ cit.}}. 
Let $X$ and $Y$ be the corresponding planar domains.  
We now describe the correspondence given by the  topological space $Z=X\times\{1,2,3\}$ endowed with the canonical projection $\pi:Z\to X$ and the map $\psi:Z\to Y$ obtained from the three continuous maps $\psi_j:X\to Y$ described in Chapman's paper:
\begin{center}
\centering
\includegraphics[scale=0.2]{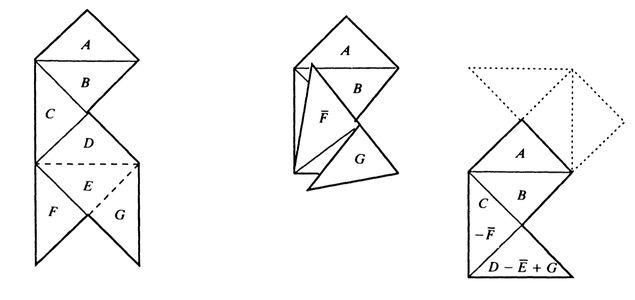}\\
\smallskip 
\end{center}
The above drawing defines the map $\psi_1:X\to Y$, obtained by folding $X$ along the dotted lines and then inserting it inside $Y$.
\begin{center}
\centering
\includegraphics[scale=0.2]{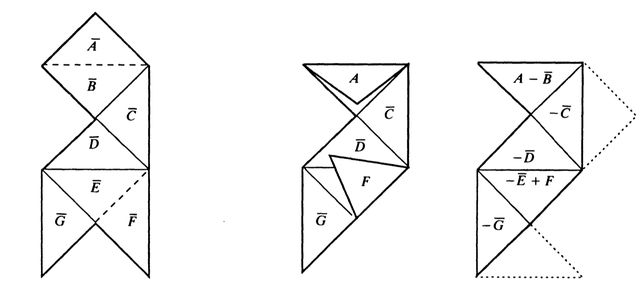}\\
\smallskip 
\end{center}
The above drawing defines the map $\psi_2:X\to Y$, obtained by folding $X$ along the dotted lines and then inserting it inside $Y$.

\medskip 
\vspace{1cm}
\begin{center}
\centering
\includegraphics[scale=0.2]{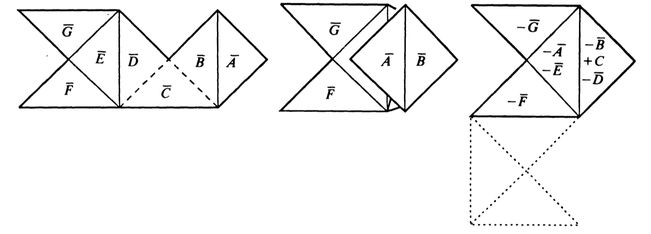}\\
\smallskip 
\end{center}
The above drawing defines the map $\psi_3:X\to Y$, obtained by folding $X$ along the dotted lines and then inserting it inside $Y$.

\medskip 
By construction the maps $\psi_j$ 
are continuous and piecewise isometric for the triangulations of $X$ and $Y$. In order to encode them in the simplest manner,
it is best to label the triangulations and then proceed by giving the table showing the correspondence. In this table the squares colored in red correspond to the map $\psi_1$, in yellow to $\psi_2$ and in green to $\psi_3$. The sign in the square specifies the determinant of the isometry mapping one triangle in $X$ to the corresponding triangle in $Y$. This isometry is uniquely specified by its orientation. Thus the table uniquely specifies the map $\psi$.

\medskip 
\vspace{1cm}
\begin{center}
\centering
\includegraphics[scale=0.5]{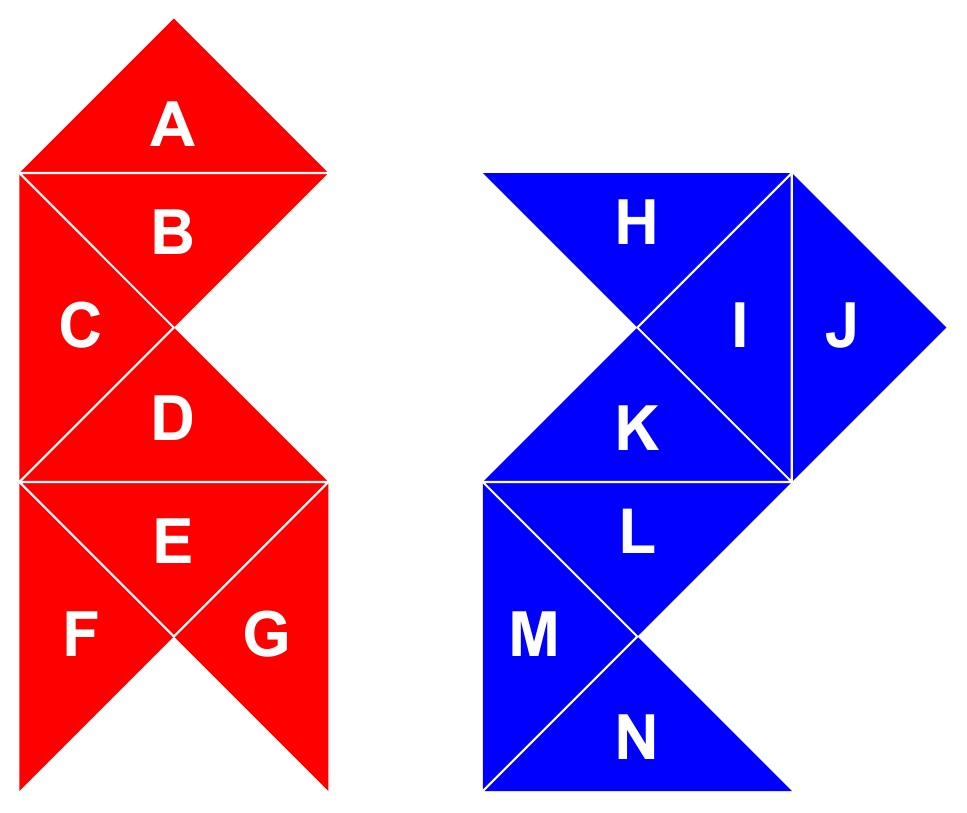}\\
\smallskip 
\end{center}

\medskip 
\vspace{1cm}
\begin{center}
\centering
\includegraphics[scale=0.7]{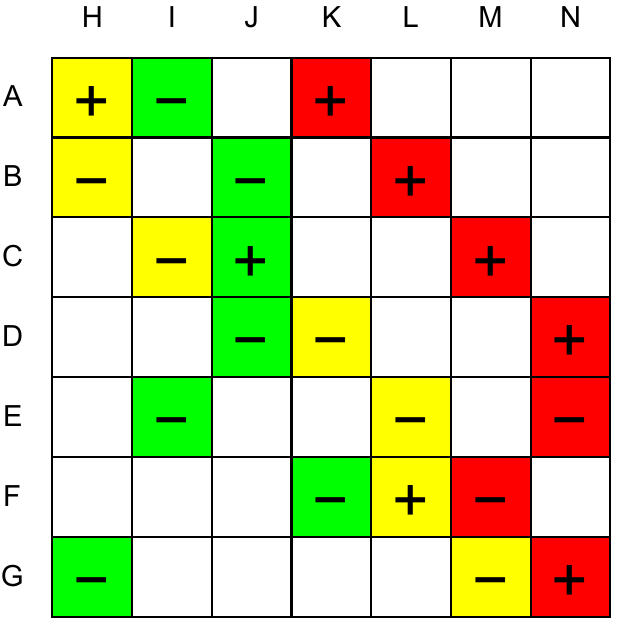}\\
\smallskip 
\end{center}

We thus have two well-defined continuous maps 
$$
\pi:Z\to X, \  \   \psi: Z\to Y
$$
and use the correspondence as the map 
$$
\gamma_Z=\psi_{!}\circ \pi^*: L^2(X)\to L^2(Y).
$$
As for correspondences in $K$-theory, the map $\psi_{!}$ is a pushforward map. Here we want to push forward functions and to that effect we use the basic fact of differential geometry:

\medskip 

{\bf Fact.}
{\it Under maps of spaces, differential forms pull back and de Rham currents push forward.}

\medskip 

Thus the pushforward of a function $f$ is obtained by dualization, i.e., viewing $f$ as a linear form $L$ on $2$-forms  and composing it with the map $\psi^*$ 
$$
L(\rho):=\int_X f \, \rho, \  \  \int_Y \psi_{!}(f)\omega = \int_Z f\, \psi^*(\omega).
$$
This makes use of the orientation of the map $\psi$, and $\psi_{!}(f)(y)$ is given  as the ``sum over the fiber" $\psi^{-1}(y)$  taking the orientation of  the tangent map to $\psi$  into account.

The goal is then to explain the result of Chapman's paper stating that the map $\gamma_Z$, $\gamma_Z(f):=\psi_{!}(\pi^*(f))$, intertwines the two Laplacians
\begin{equation}\label{intertwin}
\Delta_Y\circ \gamma_Z=\gamma_Z\circ \Delta_X.
 \end{equation} 
By construction,  the map $\gamma_Z:L^2(X)\to L^2(Y)$ is bounded but not unitary. Note also that, due to the presence of the signs in the sum over the fiber $\psi^{-1}(y)$, it is not true that if $f$ is a continuous function, then $\psi_{!}(f)$ is continuous\footnote{This is in sharp contrast with the pushforward $\gamma_Z^{(2)}$ of $2$-forms, obtained by duality from the pullback of functions. One obtains, using the volume forms $dv$ on $X$ and $dw$ on $Y$, that $\gamma_Z^{(2)}(f dv)=gdw$ where $g(y)$ is simply the sum of the $f(x)$ over the fiber $\psi^{-1}(y)\subset Z$. If $f$ is continuous so is $g$.}. In fact one can compute the function $\gamma_Z(1)$, which is piecewise constant as shown below.
\medskip 
\vspace{1cm}
\begin{center}
\centering
\includegraphics[scale=0.3]{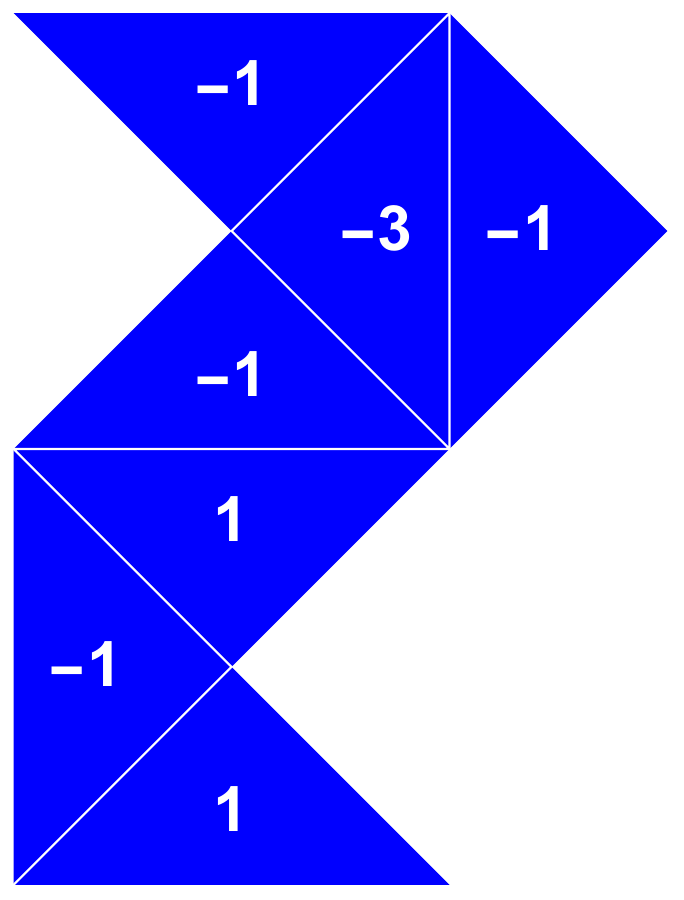}\\
\smallskip 
\end{center}

In spite of this obvious discontinuity of  the function $\gamma_Z(1)$, the map $\gamma_Z$ preserves  continuity of  functions vanishing on the boundary. Given a locally compact space $A$ we let $C_0(A)$ be the linear space of continuous functions on $A$ vanishing at infinity.

\medskip 

{\bf Proposition.} {\it Let $\overset{o}{X}=X\setminus \partial X$ and $\overset{o}{Y}=Y\setminus \partial Y$ be the interiors of the domains $X$ and $Y$. The map $\gamma_Z $ preserves continuity and induces a linear map
$$
\gamma_Z:C_0(\overset{o}{X})\to  C_0(\overset{o}{Y}).
$$}

\medskip 

In order to check the validity of this proposition, it is enough to understand what happens when one applies  $\gamma_Z$ to a test function $f$ whose small support lies around a point $x$ of one of the six inside edges of the space $X$. The correspondence is $1\to 3$ in the interior of $X$ and thus $\gamma_Z(f)$ will be nonzero in three different places in $Y$, the three points $\psi_j(x)$. What happens is that among these three points there are two which stay in the interior of $Y$ and around which the function $\gamma_Z(f)$ is a suitably transported copy of $f$. But there is one of the $\psi_j(x)$ that lies on the boundary $\partial Y$. This corresponds to a fold of the original shape. 
\begin{center}
\centering
\includegraphics[scale=0.7]{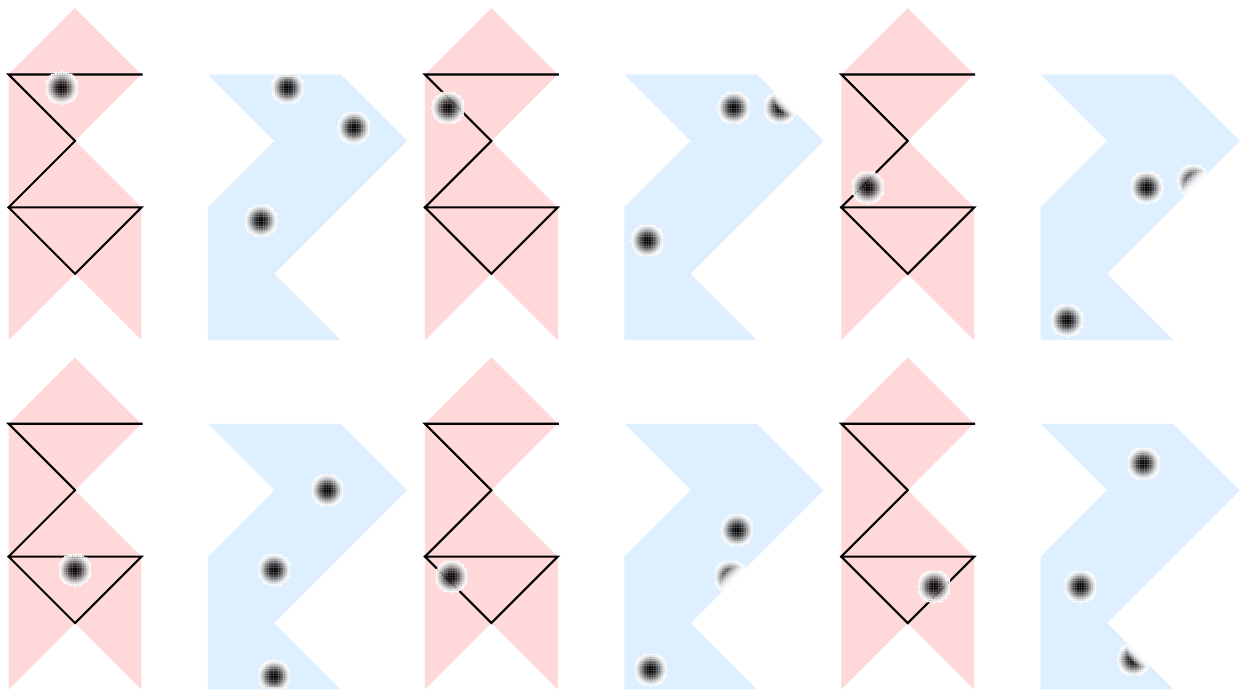}\\
\smallskip 
\end{center}
The above Figure shows the pushforward  $\gamma_Z(f)$ of test functions $f$ whose support $S$ crosses one of the six internal lines in $X$. The sign of  $\gamma_Z (f)$ is not shown; the interesting behavior is for the $\psi_j(S)$ which reaches the boundary of $Y$. There the folding happens and the pushforward vanishes on the boundary as shown in Lemma \ref{pushforward} $(i)$. The prototype example of folding is the  map defined near the real axis by
\begin{equation}\label{phi}
y\geq 0 \Rightarrow \phi(x,y)=(x,y), \  \ y\leq 0 \Rightarrow \phi(x,y)=(x,-y). 
\end{equation} 
The key property then  is the following:

\medskip 

\begin{lemma}\label{pushforward} {\it $(i)$~Let $f$ be a smooth function defined in a neighborhood $V$ of $(0,0)$ in the plane. Let  $\psi(x,y):=(x,\vert y\vert)$ be the folding map $\psi: V\to H=\{(x,y)\mid y\geq 0\}$. Then the following function $g=\psi_{!}(f)$ is of class $C^\infty$ in a neighborhood of $(0,0)$ in $H$ and vanishes on the boundary $\partial H$:
\begin{equation}\label{phi2}
 y\geq 0 \Rightarrow g(x,y)=f(x,y)-f(x,-y). 
\end{equation} 
$(ii)$~Let $f$ be a smooth function defined in a neighborhood of $(0,0)$ in the half-plane $H$ and which vanishes on the line $\partial H=\{(x,y)\mid y= 0\}$. Let $\sigma: H\times\{1,2\}\to\mathbb R^2$ be the map from two copies of $H$ to the plane given by $\sigma(x,y,1)=(x,y)$ and $\sigma(x,y,2)=(x,-y)$, the second copy being reflected, and take $f$ on both copies. Then the following function $g=\sigma_{!}(f)$ is of class $C^1$ in a neighborhood of $(0,0)$ in the plane:
\begin{equation}\label{phi1}
 y\geq 0 \Rightarrow g(x,y)=f(x,y), \  \ y\leq 0 \Rightarrow g(x,y)=-f(x,-y). 
\end{equation} }
\end{lemma} 
\proof $(i)$~The formula \eqref{phi2} shows that $g$ is smooth;  on the boundary one has $y=0$ so that the two terms in the sum cancel  and one gets the required vanishing.\newline
$(ii)$~Let $(a,0)\in \partial H$. The Taylor expansion of $f$ at this point is of the form $f(a+x,y)=\lambda y$ up to terms of order $2$ in the distance $r=d((a+x,y),(a,0))$, since $f$ vanishes identically on $\partial H$. Thus the formula \eqref{phi1} gives 
$$
g(a+x,y)=\lambda y+O(r^2),
$$
which, using the continuity of the derivative of $f$ on $\partial H$, shows that the function $g=\sigma_{!}(f)$ is of class $C^1$.
\endproof 
As explained in Chapman's paper, 
 each edge of each copy of the original shape that lies in the interior of the final shape is adjacent to its reflection on an associated copy of the original shape, and every fold lies along an outside edge of the new shape.  These conditions suffice to show that if $f$ is smooth in $X$ and vanishes on $\partial X$, then $\gamma_Z(f)$ is of class $C^1$.  
 
 \medskip

To understand  better both the continuity and the $C^1$ property of $\gamma_Z(f)$ we shall follow for each of the tiles $A,B,C,D,E,F,G$ the way they are pushed forward in the space $Y$. Each picture shows how each tile of $X$  is mapped to $Y$ by the maps $\psi_j$ where the index $j$ is indicated (and corresponds to a different color). 
\subsection*{Tiles A and B}

\begin{center}
  \begin{minipage}{0.45\textwidth}
    \centering
    \includegraphics[scale=0.4]{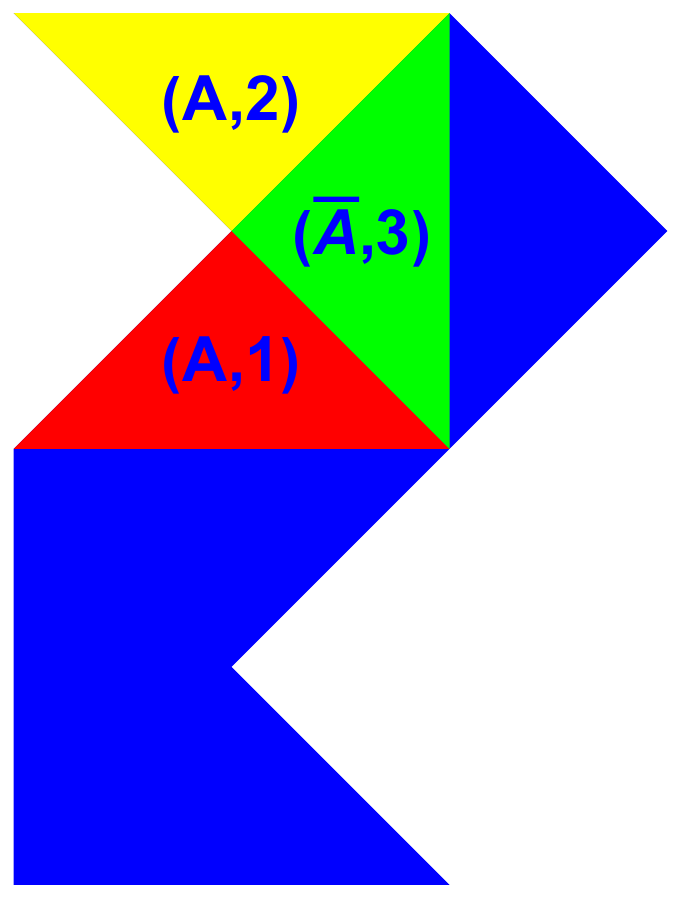}
    \smallskip

    \textit{Tile A}
  \end{minipage}
  \hfill
  \begin{minipage}{0.45\textwidth}
    \centering
    \includegraphics[scale=0.4]{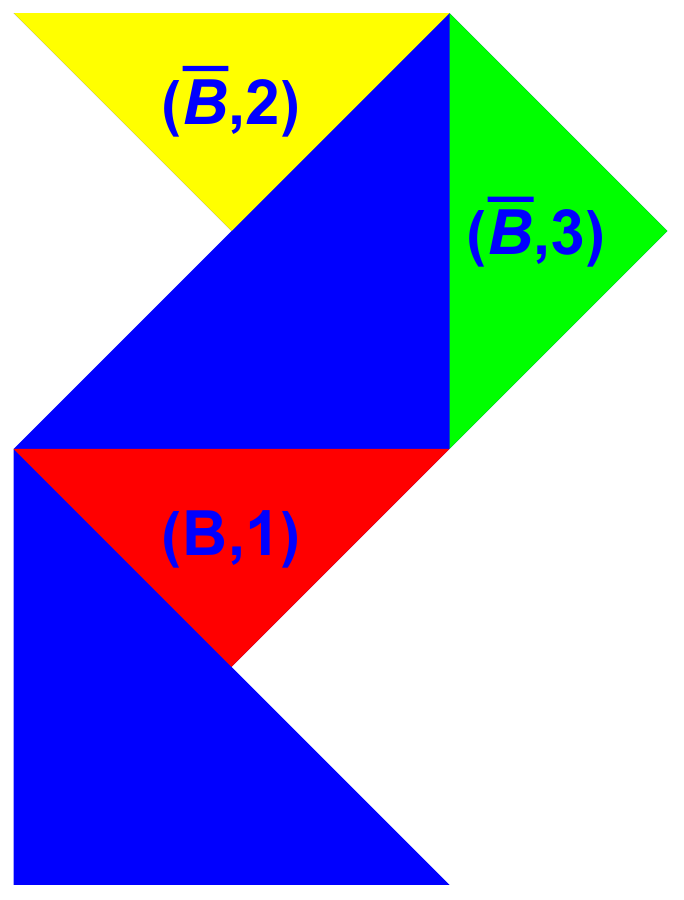}
    \smallskip

    \textit{Tile B}
  \end{minipage}
\end{center}

\subsection*{Tiles C and D}
\begin{center}
  \begin{minipage}{0.45\textwidth}
    \centering
    \includegraphics[scale=0.4]{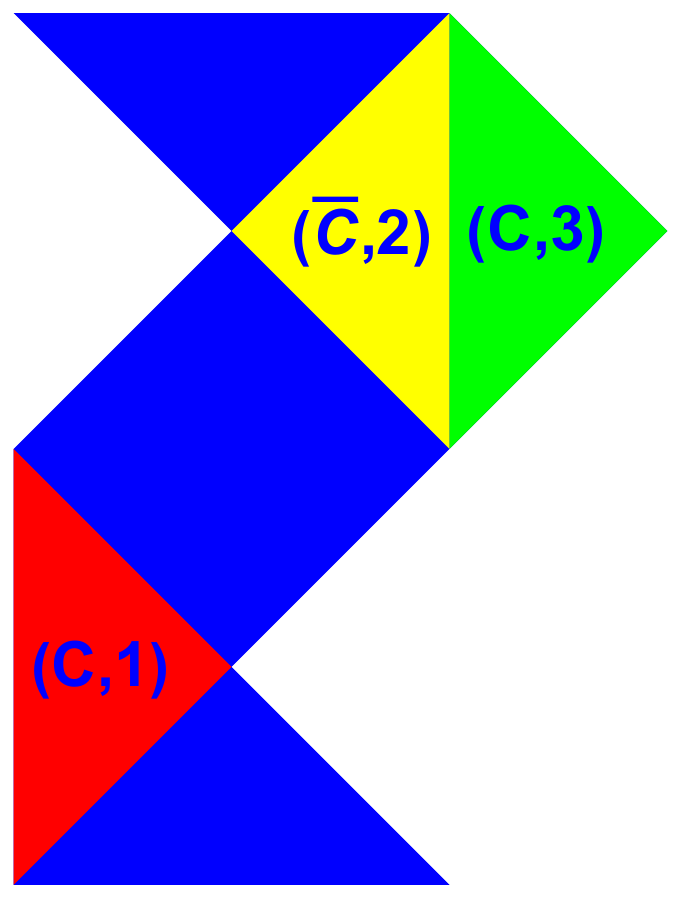}
    \smallskip

    \textit{Tile C}
  \end{minipage}
  \hfill
  \begin{minipage}{0.45\textwidth}
    \centering
    \includegraphics[scale=0.4]{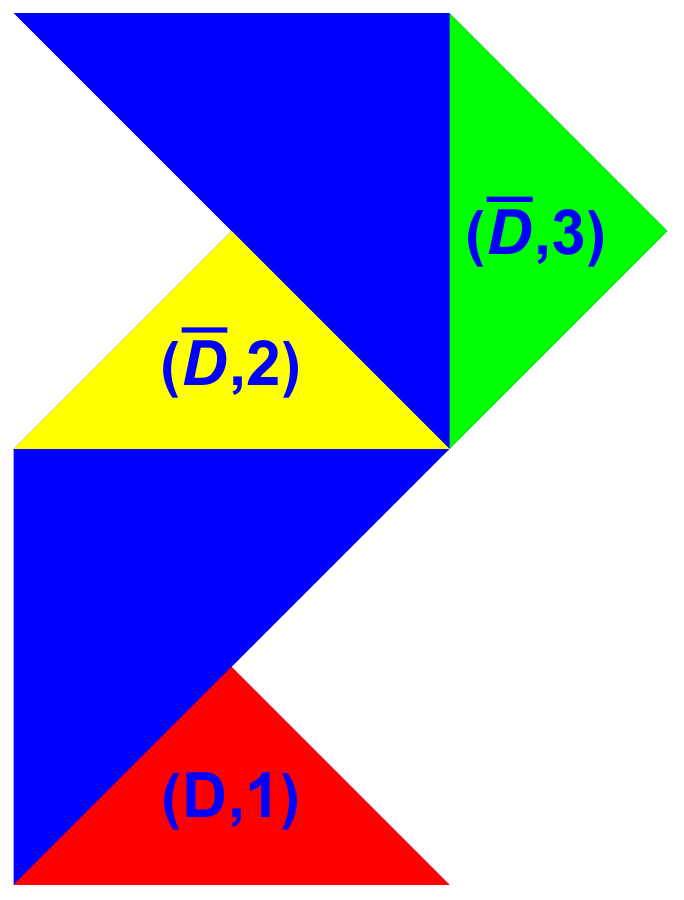}
    \smallskip

    \textit{Tile D}
  \end{minipage}
\end{center}

\subsection*{Tiles E, F, and G}
\begin{center}
  \begin{minipage}{0.30\textwidth}
    \centering
    \includegraphics[scale=0.4]{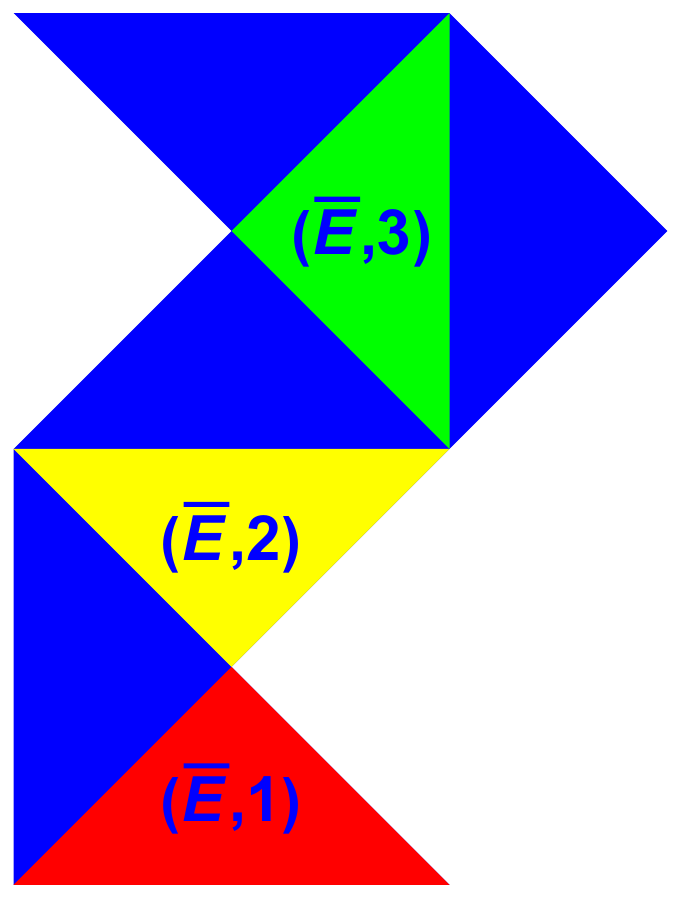}
    \smallskip

    \textit{Tile E}
  \end{minipage}
  \hfill
  \begin{minipage}{0.30\textwidth}
    \centering
    \includegraphics[scale=0.4]{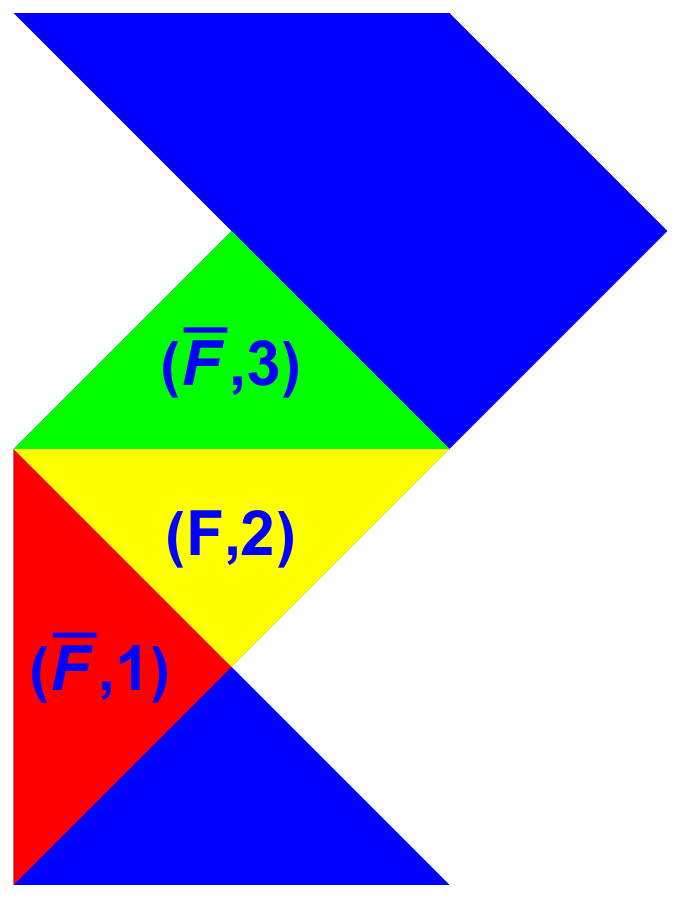}
    \smallskip

    \textit{Tile F}
  \end{minipage}
  \hfill
  \begin{minipage}{0.30\textwidth}
    \centering
    \includegraphics[scale=0.4]{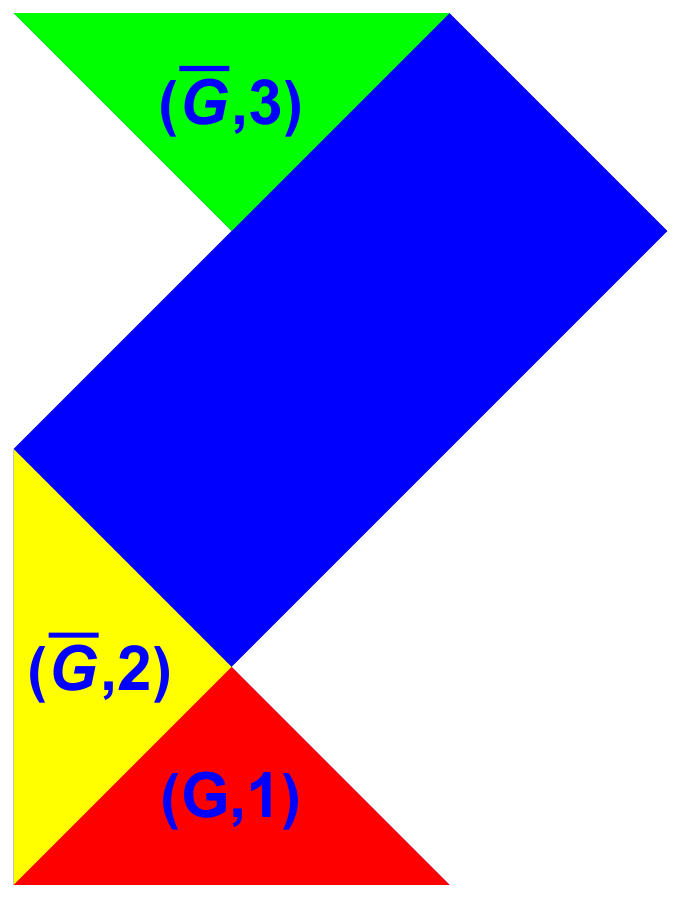}
    \smallskip

    \textit{Tile G}
  \end{minipage}
\end{center}

\subsection*{The support $\vert Z\vert$ of the correspondence $Z$}
We show that the support $\vert Z\vert$ of the correspondence $Z$ is a Moebius strip.
\begin{center}
\centering
\includegraphics[scale=0.6]{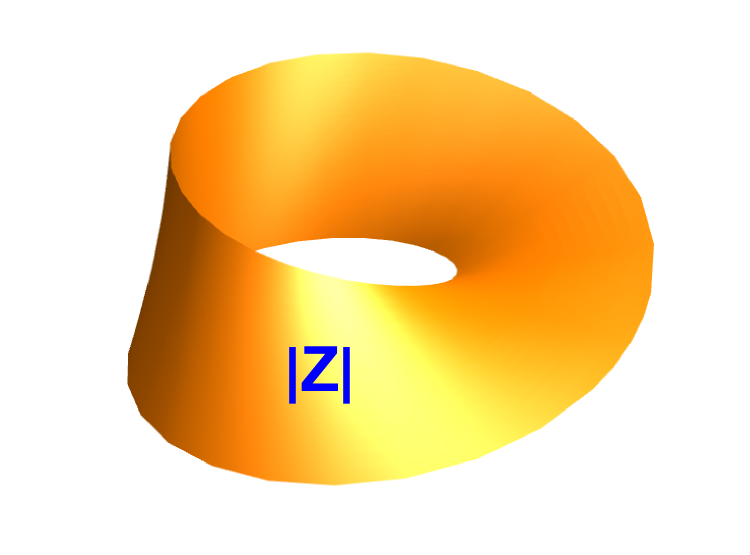}\\
\smallskip 
\end{center}
\medskip 
We label the vertices $p_j$ of $X$ and $q_j$ of $Y$ as shown in the next Figure.
\medskip 
\vspace{1cm}
\begin{center}
\centering
\includegraphics[scale=0.4]{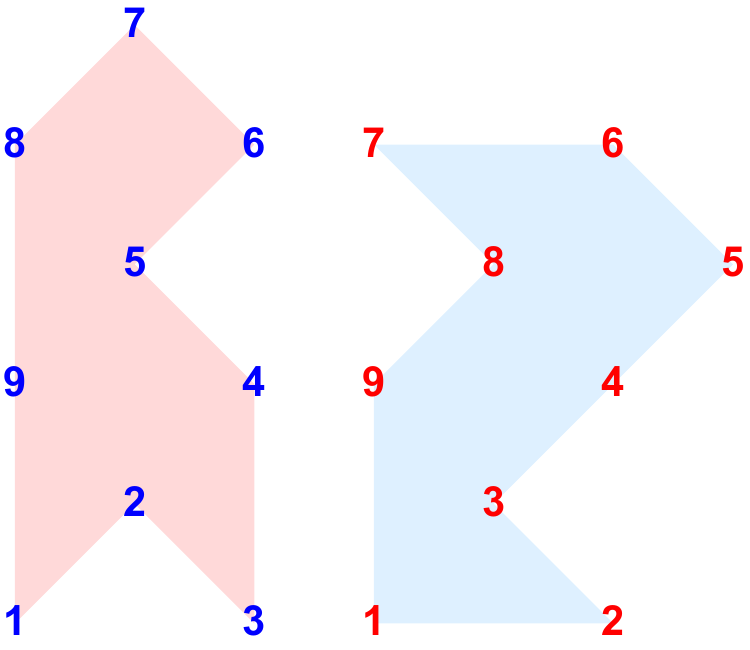}\\
\smallskip 
\end{center}
\medskip 
 We then obtain the following Lemma:

\medskip 
 
\begin{lemma} \label{ntom}   {\it $(i)$~The map $\psi=(\psi_1,\psi_2,\psi_3)$ is $1\to 3$ inside
and along the boundary from the point $p_3$ to $p_6$.\newline
$(ii)$~Along the boundary from $p_6$ to $p_7$ one has $\psi_1=\psi_3$ and the map $\psi$ is $1\to 2$. At $p_7$ it is $1\to 1$.
The double point moves on the segment from $q_4$ to $q_8$ in $Y$.\newline
$(iii)$~Along the boundary from $p_7$ to $p_1$ one has $\psi_2=\psi_3$ and the map $\psi$ is $1\to 2$. At $p_1$ it is $1\to 1$.
The double point moves on the segment from $q_8$ to $q_6$,  from $q_6$ to $q_4$ and then from $q_4$ to $q_9$ in $Y$.\newline
$(iv)$~Along the boundary from $p_1$ to $p_3$ one has $\psi_1=\psi_2$. The double point moves on the segment from $q_9$ to $q_3$,  and then from $q_3$ to $q_1$ in $Y$.}
\end{lemma}
\vspace{1cm}
\begin{center}
\centering
\includegraphics[scale=0.6]{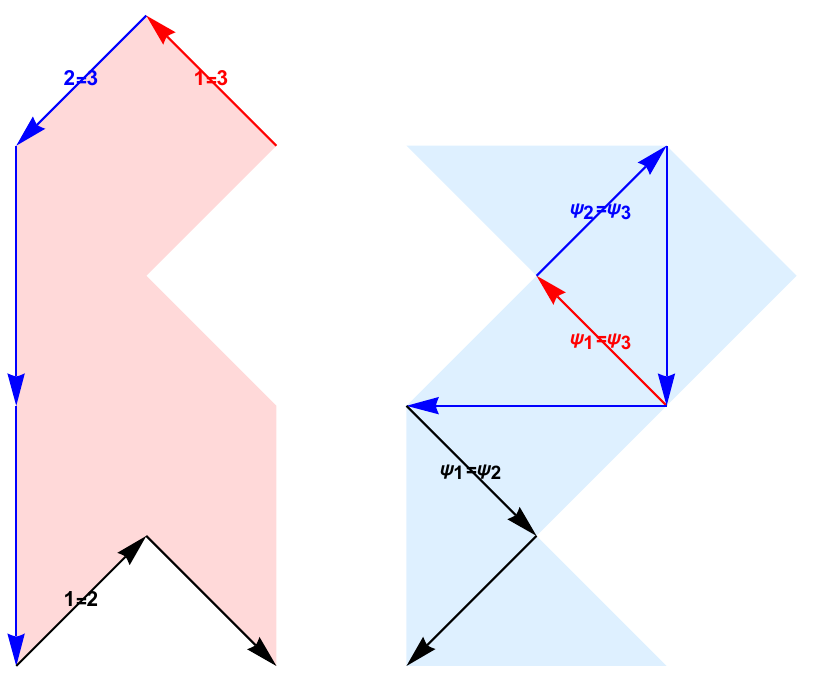}\\
\smallskip 
\end{center}
\centerline{This Figure shows the edges of $X$ along which the correspondence is $1\to 2$ and their images in $Y$}
\vspace{1cm}
\begin{center}
\centering
\includegraphics[scale=0.7]{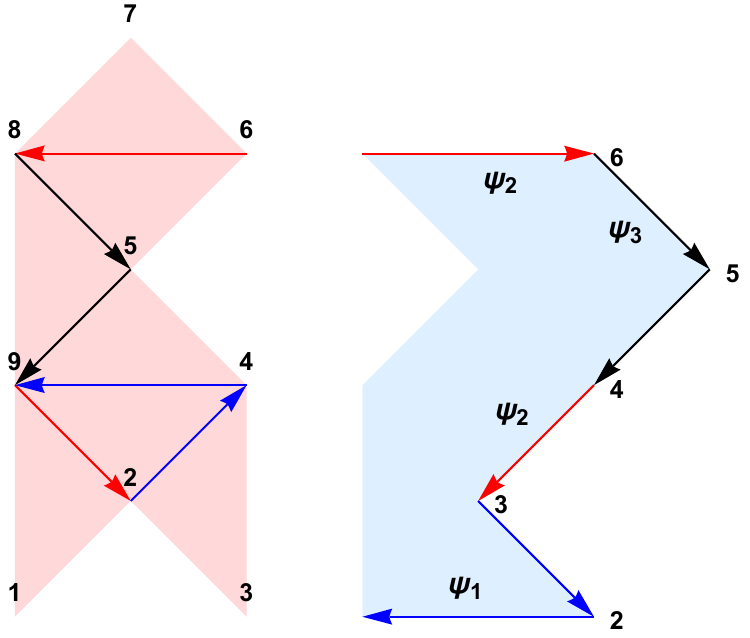}\\
\smallskip 
\end{center}
\begin{center}
This Figure shows the internal edges  of $X$ along which the correspondence reaches the boundary of $Y$ and their images in $Y$
\end{center}

\medskip

To obtain the support $\vert Z\vert$ we divide $Z$ by the relation 
$$
x\sim  y \iff \pi(x)=\pi(y) \ \& \ \psi(x)=\psi(y).
$$
\begin{center}
\centering
\includegraphics[scale=0.7]{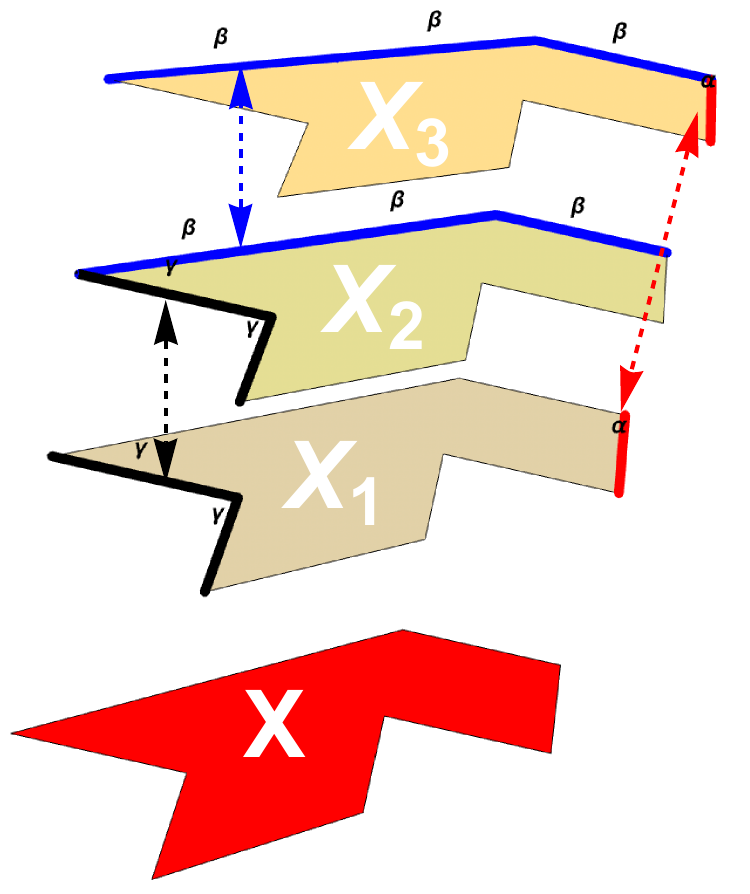}\\
\smallskip 
\end{center}

\medskip 

{\bf Proposition.} {\it The space $\vert Z\vert$ is compact, connected and homeomorphic to the Moebius strip.}

\medskip 

{\bf Proof.}  The space $\vert Z\vert$ is defined as the image in $X\times Y$ of the space $Z=X\times\{1,2,3\}$ under the map $\phi:Z \to X\times Y$ given by the pair of maps $(\pi, \psi)$.
Let us determine the equivalence relation in $Z$ given by 
$$
x\sim y \iff \phi(x)=\phi(y).
$$
If $x\sim y$ then $\pi(x)=\pi(y)=z\in X$; thus $x$ and $y$ can only differ by their label in $\{1,2,3\}$. Moreover if their labels are $i,j$ one has 
$$
x\sim y \iff \psi_i(z)=\psi_j(z). 
$$
By Lemma \ref{ntom} such an equality does not occur except when $z$ belongs to the part of the boundary $\partial X$ following the points $p_j, j\in \{6,7,8,9,1,2,3\}$; moreover, along each of these segments the pair $(i,j)$ is well determined. Note that for the points $z=p_7$ and $z=p_1$ the three $j$ are equivalent. At the topological level what matters is that $\partial X$ is divided into  four  connected intervals $I,J,K,L$ with the gluing effected as follows
$$
z \in I\Rightarrow 1=3, \  \ z\in J \Rightarrow 2=3, \  \ z\in K \Rightarrow 1=2.
$$
When we effect the gluing of three squares $S_j$ according to these rules and follow a path starting on $S_1$, crossing the boundary on $K$ to move to $S_2$ changes the orientation. Similarly,  the orientation changes when crossing the boundary $J$ in  $S_2$ to move to $S_3$ and finally crossing the boundary on $I$ in $S_3$ to move back  to $S_1$. Thus the holonomy along this path changes the orientation, and $\vert Z\vert$ is not orientable. Moreover $\vert Z\vert$ is a compact surface with Euler characteristic $0$ and one boundary circle, which with non-orientability makes it the Moebius strip.

\medskip 

{\bf Theorem.} {\it $(i)$~Both Hilbert spaces $L^2(X)$ and $L^2(Y)$ are modules over the commutative von Neumann algebra  $L^\infty(T')$ of functions on the quotient $T'$ of the basic triangle, the isosceles right triangle of the tiling, by its non-trivial isometric symmetry, acting through the maps that send each triangle of $X$ and of $Y$ onto $T'$.\newline
$(ii)$~The linear map $\gamma_Z$ is an $L^\infty(T')$-module map which intertwines the Laplacians.}

\medskip

\section{Chords}

In the same paper by Chapman\footnote{S.~J. Chapman, ``Drums that sound the same,'' \emph{The American Mathematical Monthly}, \textbf{102} (1995), no.~2, 124-138.},  he presents another concrete example of isospectral planar shapes. We shall make use of this example as a stepping stone in our attempt to construct a new invariant of geometric spaces, still of spectral nature, but one that goes beyond the information encoded in the spectrum alone. The guiding idea is that points of the geometric space define ``chords'' relative to the spectral scale provided by the eigenvalues. While the general definition of this invariant lies beyond the scope of our present discussion, this specific example will serve to illustrate the underlying principle.
\begin{figure}[H]
  \centering
  \begin{minipage}{0.45\textwidth}
    \centering
    \includegraphics[scale=0.55]{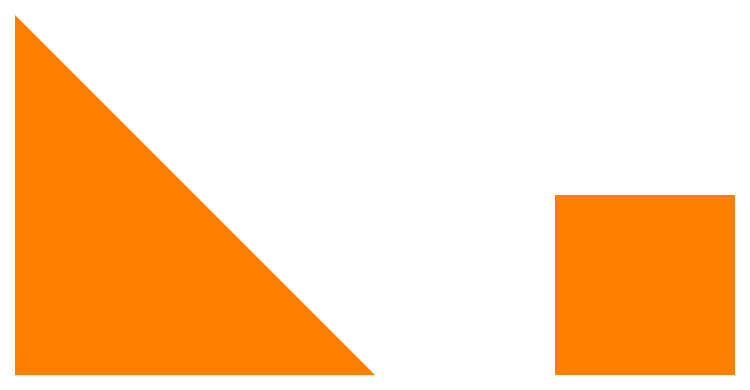}
    \caption{Shape 1 is the union of a unit square and an isosceles right triangle whose short edges have length 2.}
    \label{fig:fig1}
  \end{minipage}
  \hfill
  \begin{minipage}{0.45\textwidth}
    \centering
    \includegraphics[scale=0.55]{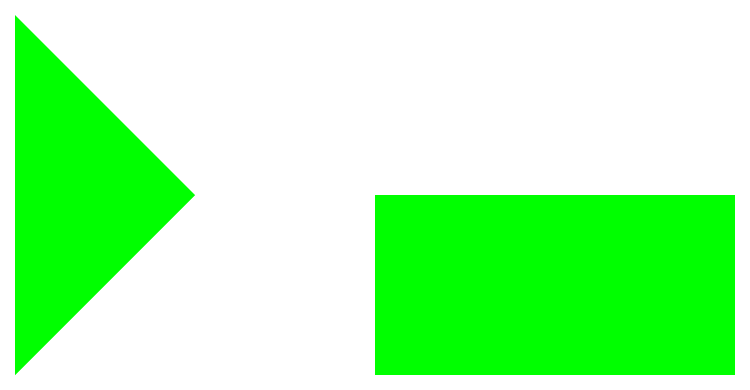}
   \caption{Shape 2 is the union of an isosceles right triangle whose long edge has length 2, with a rectangle formed by the union of two unit squares.}
    \label{fig:fig2}
  \end{minipage}
\end{figure}
\subsection*{Same spectrum}
The spectra of the two shapes are given by the square roots of the positive rational numbers appearing in the following two coinciding lists (these numbers are the eigenvalues divided by $\pi^2$, and their square roots the frequencies divided by $\pi$), where $a,b,c,d,e,f,g,h$ are all integers, each pair of indices contributing one term, the lists being taken with multiplicities.
$$
\{a^2+b^2\mid a, b>0\}\cup \{c^2/4+d^2/4\mid 0<c<d\}
=
\{e^2/4+f^2\mid e, f>0\}\cup \{g^2/2+h^2/2\mid 0<g<h\}
$$
\begin{center}
\includegraphics[scale=0.8]{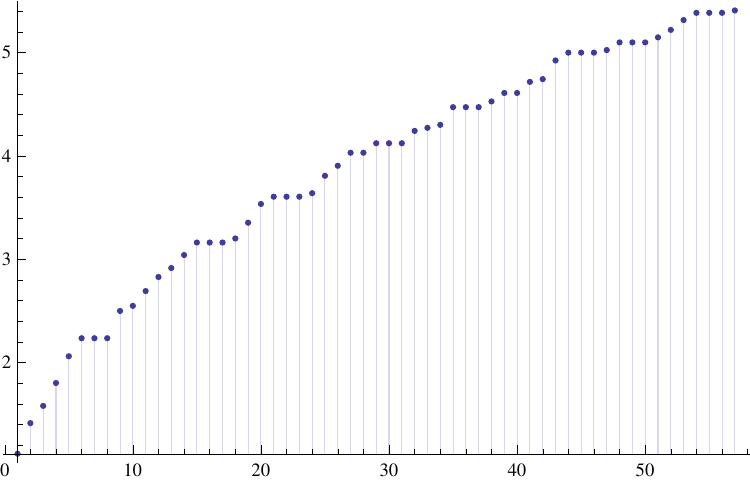}
\end{center}
\begin{center}
\includegraphics[scale=0.8]{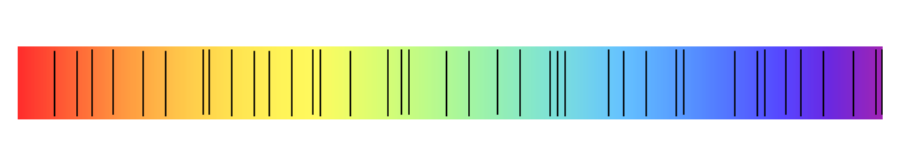}
\end{center}

Written in increasing order and with multiplicities, the common list $S$ begins as follows:
$$
S=\{\frac{5}{4},2,\frac{5}{2},\frac{13}{4},\frac{17}{4},5,5,5,\frac{25}{4},\frac{13}{2},\frac{29}{4},8,\frac{17}{2},\frac{37}{4},10,10,10,\frac{41}{4},\frac{45}{4},$$ $$\frac{25}{2},13,13,13,\frac{53}{4},\frac{29}{2},\frac{61}{4},\frac{65}{4},\frac{65}{4},17,17,17,18,\frac{73}{4},\frac{37}{2},20,20,20,\frac{41}{2},$$ $$\frac{85}{4},\frac{85}{4},\frac{89}{4},\frac{45}{2},\frac{97}{4},25,25,25,\frac{101}{4},26,26,26,\frac{53}{2},\frac{109}{4},\frac{113}{4},29,29,29,\ldots\}
$$

\subsection*{Three classes of notes}

In this example of two disconnected planar domains that nevertheless share the same spectrum, we shall interpret the spectrum as defining a musical scale, where each eigenvalue corresponds to a frequency. Drawing inspiration from the layout of a piano keyboard—with its white and black keys—we propose a refinement of this spectral scale by introducing a classification of the “keys.” Specifically, we distinguish three types of keys based on the fractional part of the square of each frequency. This refinement reveals additional structure within the spectrum and will allow us to obtain a richer invariant than the spectrum alone, by considering chords.
One looks at the fractional part of the squares of the frequencies;  these fractional parts are $\frac 14$, $\frac 12$ or $0$.
\begin{itemize}
\item 
$\frac 14$:  $\{e^2/4+f^2\}$ with $e$ odd, $f>0$ $=$ $\{c^2/4+d^2/4\}$ with
$c+d$ odd.
\item
$\frac 12$:   $c^2/4+d^2/4$ with $c,d$ odd and $g^2/2+h^2/2$ with $g+h$ odd.
\item 
$0$: $\{a^2+b^2\mid a, b>0\}\cup \{4c^2/4+4d^2/4\mid 0<c<d\}$  and  $\{4e^2/4+f^2\mid e, f>0\}\cup \{g^2/2+h^2/2\mid 0<g<h \}$ with $g+h$ even.
\end{itemize}

\begin{figure}[H]
\begin{center}
\includegraphics[scale=0.8]{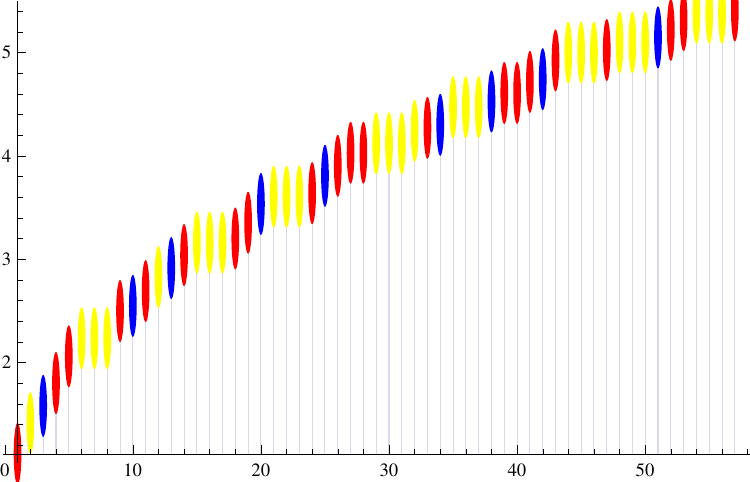}
\caption{The red keys correspond to frequencies whose square has fractional part $\frac 14$, the blue ones to $\frac 12$ and the yellow ones to $0.$}
\end{center}
\end{figure}

\subsection*{Points give chords}

Each point \( x \) in a given planar shape determines a list indexed by the spectrum: it records the values of the eigenfunctions evaluated at that point, that is, the amplitudes of each vibrational mode at the location \( x \). More precisely, to each point \( x \), one associates the sequence \( \{ \varphi_n(x) \}_{n \in \mathbb{N}} \), where \( \varphi_n \) is the eigenfunction corresponding to the \( n \)-th eigenvalue of the Laplacian. Since each $\varphi_n$ is fixed only up to sign, and only up to a rotation within its eigenspace when the eigenvalue is multiple, the chord uses, for each eigenvalue $\lambda$, the sum $\sum_k\vert\varphi_k(x)\vert^2$ over an orthonormal basis $(\varphi_k)$ of the eigenspace of $\lambda$, which is free of that choice. This collection of values encodes how the various spectral components interact locally at \( x \), providing a rich source of geometric and analytical information.

\medskip 

In musical terms, one may view the spectrum as forming a keyboard, with each eigenvalue corresponding to a specific key or pitch. The sequence \( \{ \varphi_n(x) \} \) then plays the role of a chord struck on that keyboard: each term \( \varphi_n(x) \) expresses the amplitude with which the \( n \)-th tone resonates at the point \( x \). In this way, every point of the domain gives rise to a unique harmonic signature, a chord-like superposition of spectral tones that reflects the interplay between geometry and analysis.

\medskip 

This perspective shifts the focus from the global spectrum as a static list of frequencies to a more dynamic interpretation that captures the {\it local}  spectral response. Such localized spectral data not only enrich the musical analogy but also suggest new geometric invariants arising from the patterns of interaction among eigenfunctions across the domain.

\medskip 

To illustrate this abstract notion in the context of Chapman's example, we compare the chords that can be struck on the spectral keyboard—with its three types of notes—when working with the first and the second domain. A simple analysis reveals a striking asymmetry: while the first shape allows for the construction of ``blue-red'' chords—chords involving spectral notes of these two different types—such combinations are impossible in the second shape. In other words, although the two domains share the same spectrum, the possible interactions among spectral components at individual points differ, revealing a finer invariant that escapes the classical spectral data.

\subsection*{Selberg's conjecture}
The study of the Laplace spectrum on planar domains and the existence of non-isometric
isospectral examples mark  one of the most remarkable achievements in spectral geometry.
As noted earlier, this line of research began with Milnor’s 16-dimensional counterexample
(1964)
to the question for manifolds, which Kac would make famous as ``Can one hear the shape of a drum?”, and culminated decades later
in explicit constructions of isospectral but geometrically distinct planar drums that we discussed above. These
results reveal a fundamental flexibility in the spectral data of Euclidean domains.

\medskip 

In a different direction, the problem of spectral gaps on hyperbolic surfaces has
motivated an equally rich body of work. Here the guiding question is essentially opposite:
rather than the non-uniqueness of geometry from the spectrum, one asks how strongly 
curvature and topology constrain the small eigenvalues of the Laplacian. At the heart of 
this direction lies Selberg’s \(1/4\)-conjecture, predicting that for congruence arithmetic 
surfaces the first nonzero Laplace eigenvalue satisfies \( \lambda_{1} \geq 1/4 \). This 
conjecture has inspired decades of research involving tools from harmonic analysis, 
automorphic forms, representation theory, and analytic number theory, as well as modern 
approaches such as positivity-based bootstrap methods.

\medskip

Against this backdrop, the recent probabilistic breakthrough of Nalini Anantharaman and Laura Monk introduces 
a new paradigm\footnote{N.  Anantharaman, L. Monk,  {\it Friedman-Ramanujan functions in random hyperbolic geometry and application to spectral gaps II.} 	arXiv:2502.12268.}.  Instead of deriving spectral gaps for individual surfaces, they study 
Weil-Petersson random surfaces and show that, in large genus, the first nonzero eigenvalue is 
overwhelmingly likely to lie near the  value \(1/4\). Their work reveals a deep 
statistical rigidity in the geometry of large hyperbolic surfaces and provides a 
probabilistic analogue of a softened form of Selberg’s conjecture.\endnote{
The spectral theory of the Laplace-Beltrami operator on hyperbolic surfaces occupies a central place in geometry and number theory. On the hyperbolic plane $\mathbb{H}^2$, the Laplacian
\[
\Delta = -y^{2}(\partial_x^2 + \partial_y^2)
\]
has purely continuous spectrum
\[
\mathrm{Spec}(\Delta_{\mathbb{H}^2}) = \bigl[ \tfrac14 , \infty \bigr),
\]
with no discrete eigenvalues. The generalized eigenfunctions are the hyperbolic plane waves, such as $y^{\frac12 + it}$, which diagonalize the Laplacian. The lower endpoint $1/4$ corresponds to the unitary principal series representation of $\mathrm{PSL}_2(\mathbb{R})$.

\medskip

For a hyperbolic surface $X = \Gamma \backslash \mathbb{H}^2$ of finite area, the spectral picture changes: besides the continuous spectrum $[1/4,\infty)$, present when $X$ is not compact and described by the Eisenstein series $E(z,\tfrac12 + it)$, the Laplacian has discrete eigenvalues
\[
0 = \lambda_0 < \lambda_1 \le \lambda_2 \le \cdots,
\]
those below $\tfrac14$ being called small. Selberg conjectured that for any congruence subgroup $\Gamma$,
\[
\lambda_1(\Gamma \backslash \mathbb{H}^2) \;\ge\; \tfrac14,
\]
meaning that such arithmetic surfaces have no nonzero small eigenvalues. This conjecture is closely related to the generalized Ramanujan conjecture for $\mathrm{GL}_2$ and to the analytic behavior of automorphic $L$-functions.

\medskip

A striking probabilistic perspective on this conjecture was developed by  Anantharaman 
and Monk.  Instead of studying individual arithmetic surfaces, they consider random hyperbolic surfaces of large genus. Let $\mathcal{M}_g$ be the moduli space of closed hyperbolic surfaces of genus $g$, equipped with the Weil-Petersson probability measure $\mathbb{P}_g$. For each $X \in \mathcal{M}_g$, write its Laplace spectrum as
\[
0 = \lambda_0(X) < \lambda_1(X) \le \lambda_2(X) \le \cdots.
\]
Their main theorem (2025) states that for every $\varepsilon > 0$,
\[
\mathbb{P}_g\!\left( \lambda_1(X) \geq \tfrac{1}{4} - \varepsilon \right) \longrightarrow 1
\qquad\text{as } g \to \infty.
\]
Thus, for large genus, the first nonzero eigenvalue is generically bounded away from zero, concentrating near the tempered threshold $1/4$ of the hyperbolic plane.

\medskip

Although this result does not prove the Selberg conjecture for any fixed arithmetic surface, it shows that a ``probabilistic Selberg bound’’ holds generically for random hyperbolic surfaces of large genus. In this sense, Selberg's prediction is typical from the viewpoint of the large-scale geometry of moduli space. The work of Anantharaman and Monk thus sheds new light on the interplay between hyperbolic geometry, moduli space, and spectral theory, offering a probabilistic analogue of one of the central conjectures in the theory of automorphic forms.}

\section{Milnor's example}
\label{MilnorTori}

\medskip 
Let us now look more closely at  Milnor's  example of isospectral flat tori which are not isometric.  We  use  this example  to introduce some analytic tools that are of  interest in the study of spectra of Riemannian manifolds  in general.  Starting with the circle,  the two-, three-, and higher-dimensional flat tori form a very interesting family of spaces whose spectrum can be explicitly computed. To explain all this we need to know a bit about {\it lattices}  in Euclidean spaces. A lattice in $\mathbb{R}^n$, also  called a {\it Bravais lattice} in crystallography and condensed matter physics,   is a discrete cocompact subgroup $\Gamma$ of $\mathbb{R}^n$.  It follows that, as a group,  $\Gamma$ is isomorphic to the free abelian group $\mathbb{Z}^n$. To construct a lattice we can start with a basis  $a_1, a_2, \dots, a_n$ of $\mathbb{R}^n$ and let $\Gamma$ be the set of points
$$ k_1a_1 +k_2a_2 +\dots +k_na_n$$
with $k_i \in \mathbb{Z}$. It can be shown that all  lattices are in fact constructed this way.

\medskip 

Now the flat Euclidean metric on $\mathbb{R}^n$ induces a flat Riemannian metric on the quotient space $M=  \mathbb{R}^n/\Gamma$. Topologically $M$ is a torus, but endowed with this particular  metric it is called a flat torus. A word of warning to the reader is necessary here. To be concrete, a   2-dimensional flat torus cannot be embedded in the Euclidean 3-space with a smooth (or even $C^2$) isometric embedding.\endnote{A remarkable theorem of Nash-Kuiper  implies that the flat torus admits a $C^1$ isometric embedding in Euclidean 3-space. An explicit such embedding  has  only  recently been found.  See V. Borrelli, S. Jabrane, F. Lazarus, B. Thibert, {\it Flat tori in three-dimensional space and convex integration.} PNAS, 109 (19) 7218-7223,  2012.} Thus we should carefully distinguish between the surface of a doughnut, the everyday torus,  which has a nonzero curvature,   and a flat torus whose curvature is everywhere zero.  It is rather easy to see that two flat tori are isometric if and only if the corresponding lattices are isometric. Here is an example of a two-dimensional lattice, known as the hexagonal (or triangular) lattice.  It is the set of complex numbers of the form
$ z = m+ n j$, where $m$ and $n$ are integers and $j = e^{\frac{2 \pi i}{3}}$ is a primitive  third root of   unity.

  \medskip 
 
\begin{center}
\centering
\includegraphics[scale=0.7]{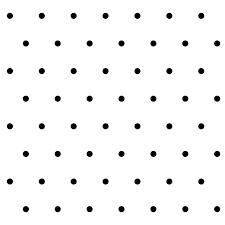}\\
\smallskip 
\smallskip
A hexagonal lattice
 
\end{center}

 Let us fix a lattice  $ \Gamma \subset \mathbb{R}^m$ in the Euclidean space  and let $M= \mathbb{R}^m/\Gamma$ be the flat torus defined by $\Gamma$.   Then, by basic Fourier analysis, the spectrum of the Laplacian on $M$ and its eigenfunctions  can be explicitly computed:
 
$$ \text{spec} (\Delta )=\{ 4 \pi^2 ||\gamma ||^2; \, \, \, \gamma \in \Gamma^*\},$$
$$ u_{\gamma}(x)= e^{2\pi i \langle \gamma, x\rangle}\quad \quad \gamma \in \Gamma^*,$$
where  $\Gamma^*$,  the {\it reciprocal lattice},    is defined as  the set of all vectors $\gamma \in \mathbb{R}^m$ such that for all $ x \in \Gamma$, $ \langle \gamma, x\rangle \in \mathbb{Z}.$  We see  that the  eigenvalues and eigenfunctions of $M$ are labeled by the  reciprocal lattice. We also note  that 
$\Gamma^{**}= \Gamma$.

\medskip 

A powerful analytic tool in the  study of lattices is the {\it lattice theta function}. This concept   goes  back to Jacobi. The  theta function  of a lattice  $\Gamma$  is the function 
$$ \theta_{\Gamma}(t) = \sum_{x \in \Gamma}e^{-\pi t ||x||^2}.$$ 
It is easy to see that the series is convergent and defines a real  analytic function for $t > 0.$
The numbers $||x||, x \in \Gamma$, are exactly the lengths of closed geodesics on $M$. For this reason the collection of numbers $\{ ||x||, x \in \Gamma \}$, counted with multiplicity, is called the {\it length spectrum} of $M$. We see a {\it duality} at work here between the spectrum of $M$ and the length spectrum of the dual torus $M^*= \mathbb{R}^m/\Gamma^*$. 
 Moreover, lattices $\Gamma_1$ and $\Gamma_2$  have  the same length spectrum if and only if they have the same theta functions. We can encode the spectrum into what we can rightly  call the heat trace defined by
 $$ \text{Tr}(e^{-t \Delta}) = \sum e^{- \lambda_i t}.$$
 Now there is a remarkable formula that relates the  spectrum of $M$ on  the left-hand side to its length spectrum, on the right:
\begin{equation} \sum_{\gamma^* \in \Gamma^*}e^{-4 \pi^2 ||\gamma^*||^2 t}
= \frac{\operatorname{vol}(M)}{(4 \pi t)^{m/2}}\sum_{\gamma \in \Gamma }e^{- ||\gamma||^2/4 t}, \label{trace1a}
\end{equation}
where the volume of the flat   torus  $M$ is  denoted by  $\operatorname{vol}(M)$.      This formula is the Poisson summation formula over $\Gamma$ applied to a Gaussian.      It is an example, the simplest of its type in fact, of a  {\it trace formula.} Why a trace formula? Well, the reason is that it computes the trace of an operator, namely the heat operator $e^{-t \Delta}$ of $M$,  in terms of the geometry of the situation, that  is,  lengths of closed geodesics on $M$. It is here that the ideas of analytic number theory and spectral geometry merge. An immediate consequence of \eqref{trace1a}   is  the asymptotic expansion of the heat trace near $t=0$
\begin{equation}\text{Tr} e^{-t \Delta} \sim \frac{\operatorname{vol}(M)}{(4 \pi t )^{m/2}} \quad \quad (t\to 0).  \label{trace2}
\end{equation}

\medskip 

A lattice $\Gamma \subset \mathbb{R}^n$  is called {\it self-dual} if $\Gamma = \Gamma^*$. In this case $\operatorname{vol}(M) =1$ and the trace formula  leads to a remarkable  invariance property for  its theta function, namely

\begin{equation} \label{functional}
\theta_{\Gamma}(t)= t^{-\frac{n}{2}} \theta_{\Gamma}(\frac{1}{t}).
\end{equation}
This is the  \emph{Functional Equation for Theta Series}. Riemann, in his celebrated number theory paper of 
1859, used this identity for $n=1$ to derive the analytic continuation and the functional equation of the zeta function. To put the functional equation to good use, let us define the function $\vartheta_{\Gamma}(z)$ for $z$ in the upper half-plane by 
$$ \vartheta_{\Gamma}(z)= \theta_{\Gamma}(-iz).$$
Note that:
\begin{enumerate}
\item The function $\vartheta_{\Gamma}(z)$ is holomorphic in  the upper half-plane $\mathbb{H}$ and also holomorphic at infinity. 

\item It follows from the functional equation \eqref{functional} that 
\[
\vartheta_{\Gamma}(z)= \left(\frac{z}{i}\right)^{-\frac{n}{2}} \vartheta_{\Gamma}(-\frac{1}{z}).
\]

\item  If we assume $||x||^2 \in 2 \mathbb{Z}$ for all $x \in \Gamma$ then we have  the periodicity property 
\[
\vartheta_{\Gamma}(z+1)=\vartheta_{\Gamma}(z).
\]
\end{enumerate}
  We can summarize   all this by saying that for  self-dual lattices satisfying the condition of item 3, the  theta function $\vartheta_{\Gamma}(z)$ is an \emph{elliptic modular form of weight $n/2$} (the dimension $n$ of an even self-dual lattice is divisible by $8$, so that $(z/i)^{n/2}=z^{n/2}$).
For $n=16$ we get an elliptic modular form of weight $8$. It is known in the theory of modular forms\endnote{See e.g.\ Jean-Pierre Serre, {\it A Course in Arithmetic}, Springer-Verlag.} that  the space of elliptic modular forms of weight $8$ is one-dimensional.
Now, following Ernst Witt,  let us consider   lattices  $\Gamma=\Gamma(8)\oplus\Gamma(8)$ and $\Gamma'=\Gamma(16)$, where $\Gamma(n)$, for $n=8$ and $n=16$, is the set of points of $\mathbb{Z}^n\cup(\mathbb{Z}+\frac12)^n$ whose coordinates have an even sum (Serre's $\Gamma_8$ and $\Gamma_{16}$, also written $E_8$ and $D_{16}^+$). Both are self-dual and even, that is, satisfy the condition of item 3, and so do $\Gamma$ and $\Gamma'$. Since both $\vartheta_{\Gamma}(z)$ and $\vartheta_{\Gamma'}(z)$ are elliptic modular forms of weight $8$, there should be a constant $c$ such that
\[
\vartheta_{\Gamma}(z)=c\, \vartheta_{\Gamma'}(z), \qquad \text{for any }z\in \mathbb{H}.
\]
Taking the limit $z\rightarrow \infty$ implies that $c=1$. Therefore,
\[
\vartheta_{\Gamma}(z)= \vartheta_{\Gamma'}(z), \qquad \text{for any }z\in \mathbb{H}.
\]
Or, equivalently, for $t>0$ 
\[
\theta_{\Gamma}(t)=  \theta_{\Gamma'}(t).
\]
This shows that the lattices $\Gamma$ and $\Gamma'$ are isospectral. They are, however, not isometric: their 480 vectors $x$ with $||x||^2=2$ form the root system $E_8\oplus E_8$ in $\Gamma$ and $D_{16}$ in $\Gamma'$, which are not isomorphic. To put it differently, we now have two flat tori of dimension 16 that are isospectral but not isometric.

\medskip

As an illustration, let us  consider the integer lattice $\mathbb{Z}$ in $\mathbb{R}$. Its quotient  space is the circle $S^1$, with a   perimeter  of 1. The lattice theta function in this case is identical  to  Jacobi's {\it theta function of the third kind}  
$$\theta (t) = \sum_{n\in \mathbb{Z}} e^{- \pi n^2t},  \quad \quad t>0.$$
The functional equation \eqref{functional} then gives the functional equation  or {\it modularity} of  the theta function
$$ \theta (t) = \frac{1}{\sqrt{t}}\theta (\frac{1}{t}). $$
 Riemann, in his   paper of 1859 on the distribution of primes,\endnote{Riemann, Bernhard, {\it \"Uber die Anzahl der Primzahlen unter einer gegebenen Gr\"osse.} Monatsberichte der Berliner Akademie, 1859.  In Gesammelte Werke, Teubner, Leipzig (1892).} used this relation, in combination with the Mellin transform,  to give a second proof of  the analytic continuation and functional equation of his zeta function. (His first proof used Cauchy's residue  theorem.)
Notice that the  modular property shows that  near $t=0$  we have an   asymptotic expansion of the heat trace of the form
$$ \text{Tr}(e^{-t \Delta}) \sim \frac{1}{\sqrt{4 \pi t}}. $$
In a way, as we shall soon see,   many of the ideas used in spectral geometry, like heat kernel expansion,  spectral zeta function and trace formulas, are extensions of ideas we sketched above for the case of flat tori.

\section{Heat kernel and asymptotic expansions}

\medskip

The study of the spectrum  of Riemannian manifolds took a decisive step forward with the groundbreaking work of Minakshisundaram and Pleijel, who introduced the heat equation and heat kernels, as well as spectral zeta functions for Riemannian manifolds.\endnote{Minakshisundaram and Pleijel. {\it Some properties of the eigenfunctions of the Laplace-operator on Riemannian manifolds.} Canadian Journal of Mathematics. 1: 242-256, 1949.} These tools brought the study of the spectrum closer to its origins in physics and yielded significant rewards.
To go  further into the subject, let us first consider a flat Euclidean space, where the heat equation takes the form 
$$\frac{\partial u }{\partial t} = -\Delta u,$$ with a formal solution  $u= e^{-t \Delta}u_0$ for an initial temperature distribution $u_0$. Now suppose we have a Riemannian manifold $(M, g)$, where   $\Delta =d^* d$ is  the Laplacian on functions. We want to introduce a function $k(t, x, y)$ for $t>0$ and $x, y \in M$, which we call the heat kernel.
To understand the heat kernel, let us imagine a fictitious heat particle of one unit at time zero located at the point $x$. This heat particle will diffuse instantaneously and reach every point in the space. The function $k(t, x, y)$ denotes the amount of the heat at time $t$ at point $y$, assuming the initial condition of the delta function at $x$. Remarkably, the heat kernel $k$ is symmetric in $x$ and $y$, despite the fact that the manifold need not be symmetric at all, indicating that  a kind of reciprocity is at work in heat diffusion.
If we have a distribution of the heat, $u_0$, at time $t=0$, we can calculate the temperature at any point $x$ and time $t$ using the equation 
$$u(t, x) = \int k(t, x, y) u_0(y) dy.$$ This formula captures the diffusion of heat through the manifold and provides insight into its properties. We can compute the 
trace of the heat operator  in two ways, using its eigenvalues or its kernel, and obtain the formula
$$ Z (t) = \text{Tr} \, e^{-t \Delta} = 
 \sum e^{-t \lambda_i}= \int_M k(t, x, x) d \text{vol}_x. $$
Explicit formulas for heat kernels are only known for manifolds with high degrees of symmetry like homogeneous spaces of Lie groups with their natural invariant metrics. 
For example, in the Euclidean space, the heat kernel has an explicit formula given by the Gaussian kernel 
$$ k(t,x,y) ={\frac {1}{(4\pi t)^{d/2}}}e^{-\|x-y\|^{2}/4t}\qquad x,y\in \mathbb {R} ^{d},  \, t>0. $$

\medskip

For our second example let us write down the heat kernel of a flat torus $M= \mathbb{R}^m/\Gamma$. This we can easily obtain  by averaging the Gaussian over the group $\Gamma$:
$$k(t, x, y)= \frac{1}{(4 \pi t)^{m/2}}\sum_{\gamma \in \Gamma }e^{- ||x-y+ \gamma||^2/4 t}. $$
It is quite hard to guess the behavior of this function for values of $t$ near 0. But  we can use \eqref{trace1a}  to obtain   the asymptotic expansion of the heat trace  in the form
$$\text{Tr} e^{-t \Delta} \sim \frac{\operatorname{vol}(M)}{(4 \pi t )^{m/2}} \quad \quad (t\to 0). $$
We shall soon see that the reason we don't have more terms is that we are  dealing with a flat space. In general we shall have an infinite number of terms.

\medskip

In fact, what   Minakshisundaram and Pleijel understood in their 1949  paper was that there is a similar  formula for all closed Riemannian  manifolds.  What happens is that the curvature of the manifold affects   the heat diffusion and causes an infinite number of correction  terms to appear in the heat kernel. They showed that, in particular, if we look at the heat kernel along the diagonal, we obtain an asymptotic expansion of the form 
$$k(t, x, x) \sim \frac{1}{(4 \pi t)^{m/2}}   \sum_{j=0}^{\infty} a_j (x) t^{j}\quad t\to 0,$$
where $m$ is the dimension of the manifold. 
They could also compute the leading term and showed that in fact
$$a_0 (x) =1.$$
 Now this is a very deep fact since, combined with another circle of deep ideas, namely the Tauberian theory of Hardy and Littlewood,      it implies  Weyl's  asymptotic law for the growth of eigenvalues of a closed Riemannian manifold.

 \medskip

 What about the other terms in the expansion? Well, it took several  years to compute even the first few  terms. The first steps were taken by Berger in 1966\endnote{M. Berger, {\it Sur le spectre d'une vari\'et\'e riemannienne.} C. R. Acad. Sci. Paris S\'er. A 263: 13-16 (1966).} and   by McKean and Singer in   1967\endnote{H. P. McKean, Jr., I. M. Singer, {\it Curvature and the eigenvalues of the Laplacian.} J. Differential Geom. 1(1-2): 43-69 (1967).}  when  they showed that  the next term is in fact the scalar curvature:
$$ a_1 (x) = \frac{1}{6}S(x). $$
 It was  eventually shown by Peter Gilkey  that  $a_i (x)$ are    universal polynomials in the Riemann curvature tensor  and its covariant derivatives. We give the list of the first three terms. Beyond the third term the expressions are way too complicated, and their number of terms grows rapidly with the order ($a_3$ already has 17), reaching thousands for higher ones. 
\begin{eqnarray*}
a_0(x) &=&1\\
a_1 (x) &=& \frac{1}{6}S(x) \\
a_2 (x) &=& \frac{1}{360}( 2 |R (x)|^2 - 2|\text{Ric}(x)|^2  +5 |S (x)|^2 - 12 \Delta S(x)),
\end{eqnarray*}
where $R$ is the Riemann curvature tensor and Ric is the Ricci curvature tensor, and the absolute values denote the natural norms on the space of tensors induced by the Riemannian metric. 

\medskip 

One way to put these relations to good use is to 
 compute the heat trace  $\text{Trace} (e^{-t \Delta}) $ in two ways, using its eigenvalues or its kernel, and obtain 
$$ \sum e^{-t \lambda_i}= \int_M k(t, x, x) d \text{vol}_x. $$
We can summarize this relation as 
$$\text{Spectral Sum = Geometric Sum,}$$
relating the spectrum to geometry in a beautiful manner. This equality is  of course an elaborate form of the primordial trace formula relating the eigenvalues of a matrix $A= (a_{ij})$ to its diagonal elements:
$$ \sum \lambda_i = \sum a_{ii}.$$
Now we can compute the geometric sum, using the heat  kernel  expansion:
\begin{equation}  \sum e^{-t \lambda_i} =  \int_M k(t, x, x) d \text{vol}_x   \sim   (4 \pi t)^{\frac{-m}{2}} \sum_{j=0}^\infty a_{j} t^j  \quad  \quad (t \to 0),  \label{aexp}
\end{equation}
where 
$$a_{j}  =  \int_{M}  a_j  (x, \Delta) dx.$$
Hence,  we see that  the $a_j$, the {\it DeWitt-Gilkey-Seeley coefficients} announced in Section~\ref{musicshape}, are manifestly spectral  invariants. Moreover we have 
 \begin{eqnarray}a_{0}& =  &\int_{M}  d \text{vol}_x    = \operatorname{vol}(M), \label{heat1} \\ 
 a_{1}& =  &\int_{M} a_1 (x, \Delta) d \text{vol}_x  = \frac{1}{6}\int_M S(x) d\text{vol}_x. \label{heat2}
 \end{eqnarray}

Tauberian theory and  $a_0(x) =1 $ imply  {\it Weyl's asymptotic law}  for closed Riemannian manifolds:
$$ N(\lambda) \sim \frac{\operatorname{vol}(M)}{(4 \pi )^{m/2} \Gamma (1+m/2)} \lambda^{m/2}  \quad \quad \lambda \to \infty. $$
Here, $\operatorname{vol}(M)$ denotes the volume of the manifold $M$,  $\Gamma$ is the gamma function and 
$$ N(\lambda) = \# \{\lambda_i \leq \lambda \}$$
is the eigenvalue counting function. This is the law of Section~\ref{WeylAsymptotic}, its constant being $\omega_m/(2\pi)^m$, where $\omega_m$ is the volume of the unit ball in $\mathbb{R}^m$.
 Also, the second relation, $a_1(x) = \frac{1}{6} S(x),$  shows that  the total scalar curvature of a Riemannian manifold is a spectral invariant. Altogether, this means that one can extract information about the dimension, volume, and total scalar curvature of a closed Riemannian manifold by studying its spectrum. In other words, one can ``hear" these geometric properties of the manifold through the eigenvalues of its Laplace  operator.

\medskip 

For an interesting example,   let us take a look at the heat trace $Z(t)$ of  the two-dimensional round sphere  $S^2$. We saw earlier that the  spectrum of  the round sphere $S^2$ consists  of numbers $k(k+1)$ with multiplicity $2k+1,$ where $k$ is a non-negative integer. Hence we have 
\begin{equation*}
Z(t) = \sum_{k = 0}^\infty (2k + 1) e^{-(k^2 + k)t}.
\end{equation*}
Now it is not so easy to guess the behavior of this function near $t=0$. But luckily there is a tool that was discovered by Euler, called the
{\it Euler-Maclaurin summation formula}. It relates integration and summation in a most unexpected way:  
$$\sum_{k=a}^b f(k) \sim  \int \limits_a^b f(x) dx + \frac{f(a)+f(b)}{2} + \sum_{k=2}^m \frac{B_k}{k!}(f^{(k-1)}(b)-f^{(k-1)}(a)),  $$
where $B_0=1$, $B_1=-\frac{1}{2}$, $B_2=\frac{1}{6}, \dots$ are the {\it Bernoulli numbers}.  For the family $f_t(x)=(2x+1)e^{-(x^2+x)t}$ of the sphere, with $a=0$ and $b=\infty$, the sign $\sim$ means that as $t\to0$ the remainder, the difference of the two sides, is smaller than any given power of $t$ once $m$ is large enough.  Using the Euler-Maclaurin formula we can  compute the first few terms of the asymptotic expansion of the heat trace $Z(t)$  to obtain
\begin{equation} Z(t) \sim  \frac{1}{4 \pi t}\left(4 \pi+\frac{4}{3} \pi t + \ldots \right). \label{RoundS}
\end{equation}
Using \eqref{heat1} and \eqref{heat2}, we can now  compute  the area and the total scalar curvature of the round sphere from the first two terms of its heat 
trace   expansion:  
 $$ \text{Area}\left(S^2\right) = 4\pi$$ and $$\frac{1}{3}\int_{S^2} K\,dA = \frac{4}{3}\pi,$$ 
 which of course confirms what we already know   about
 the round sphere. Here  $K= \frac{1}{2} S= 1$ is the Gaussian curvature of a round sphere of radius 1.   We   invite the reader to think about the asymptotic series \eqref{RoundS}. There are infinitely many terms in this series and we have only given the geometry  behind the first two terms. What is the meaning of the other terms? Is the series convergent? If not, is it Borel summable?

\medskip 

As we said earlier,  the heat trace $Z(t) = \sum e^{- \lambda_i t}$ can be thought of as a generating function encoding the Laplace spectrum of a manifold. It has analogues in number theory called {\it theta functions} and also an analogue in statistical mechanics called the {\it partition function.}
Another important analytic tool in the study of the spectrum of spaces is the so-called {\it spectral zeta function}, which was also introduced  by Minakshisundaram and Pleijel.  It is defined as
 \[\zeta_{\Delta} (s) := \sum  \lambda_{j}^{-s},  \]
 where the summation is over nonzero eigenvalues. We can also write it as
$$ \zeta_{\Delta} (s)= \text{Trace}( \Delta^{-s}).  $$
To be convinced that this is really an analogue of Riemann's zeta function\endnote{Sometimes even the simplest calculations of spectra can lead to unexpected applications. 
Consider the  boundary value problem for the interval  $[0, 1]$:
$$ -f'' = \lambda f, \quad \quad f(0)=f(1)=0.$$ 
Its eigenvalues and eigenfunctions are easily computed
$$ \lambda_n =\pi^2 n^2, \quad \quad f_n = \sqrt{2} \sin \pi n x, \quad n=1, 2,\cdots.$$
The Laplacian $ \Delta f=-f''$ is 1-1, onto from the smooth functions on $[0,1]$ with $f(0)=f(1)=0$ to $C^{\infty}[0, 1]$. Its inverse is an integral operator $K$ with a continuous (piecewise smooth) kernel that can be easily computed as 
$$  G(x, y) =\begin{cases} y(1-x) \quad \text{for}\,  y\leq x\\
x(1-y)  \quad \text{for}\,  x\leq y
\end{cases}. 
$$

Now  $K^m$, $m=1, 2, \cdots$, is an integral  operator with kernel 
$$k_m (x, y)=\int_{[0,1]^{m-1}} G(x, z_1)G(z_1, z_2)  G(z_2, z_3)\cdots G(z_{m-1}, y)  dz.$$
This allows us to compute  zeta values at even integers, since clearly we have:
$$ \text{Tr}(K^m)= \frac{1}{\pi^{2m}} \zeta (2m),$$
and hence
$$ \zeta (2m)= \pi^{2m}  \int_{[0,1]^{m}} G(x, z_1)G(z_1, z_2)  G(z_2, z_3)\cdots G(z_{m-1}, x)  dx dz.$$

This integral  can be computed easily for $m=1, 2$ and, with Mathematica, also for $m=3$, and of course gives the right Euler values. This leads to the guess that in general 
\begin{equation}
     (-1)^{m+1}\frac{B_{2m}(2\pi)^{2m}}{2(2m)!}= \pi^{2m}  \int_{[0,1]^{m}} G(x, z_1)G(z_1, z_2)  G(z_2, z_3)\cdots G(z_{m-1}, x)  dx dz. \label{zetavalue}
\end{equation}
The left-hand side is Euler's formula for zeta values at even positive integers in terms of Bernoulli numbers. 
We invite the  reader to verify   \eqref{zetavalue}.}, let us note that for a round circle of radius 1, the spectral zeta function of the circle  relates  to Riemann's zeta function as follows:
$$ \zeta_{\Delta} (s)= 2 \zeta (2s). $$

\medskip

In general, using Weyl's law we see that  $\zeta_{\Delta}  (s)$ is holomorphic in $\text{Re}\, s> m/2,$  where $m$ is the dimension of the manifold. 
Similar to Riemann's zeta function, these spectral zeta functions have a meromorphic extension to the whole complex plane with an interesting pole structure. But they dramatically differ from Riemann's zeta function in that in general they lack the symmetry of zeta and have  no functional equation. The proof of the meromorphic extension  follows Riemann's proof for zeta.  One writes zeta as the Mellin transform of theta and uses the asymptotic expansion of the heat trace.  More precisely we can write
$$\lambda^{-s} = \frac{1}{\Gamma(s)} \int_0^\infty e^{-\lambda t}   t^{s-1} \, dt \quad \quad \text{Re}(s)>0, $$
and hence
\begin{eqnarray*}\zeta_{\Delta}(s) &= &\frac{1}{\Gamma(s)} \int_0^\infty \big(\text{Trace}(e^{-t \Delta} ) - \dim\ker\Delta\big) t^{s-1} \, dt.
\end{eqnarray*}
 Now using the asymptotic expansion \eqref{aexp}, it readily follows that  $\zeta_{\Delta}(s)$    has a meromorphic extension to the whole complex plane with
simple poles which are located within the set
$$\frac{m}{2}-j, \quad \quad j=0, 1, \cdots.$$
The point $s= m/2$ is always a pole and the residue of the spectral zeta function at that point gives the volume of the manifold, up to a universal constant.  Also, the origin  $0$ is always a regular point.
 Using  the Mellin transform as we did above, it can be seen that  the spectral zeta function  is more or less equivalent to the heat trace asymptotic expansion near zero. But the spectral zeta function has its own merits, and is indispensable, e.g.\ for defining the {\it regularized determinant of the Laplacian} and the 
{\it analytic torsion} of a Riemannian manifold. 

\medskip 
Spectral geometry encompasses a wide range of mathematical and physical concepts, but one particularly important theme is the study of {\it trace formulae}. This topic builds upon Weyl's law, but goes even further to explore the deep connections between number theory, geometry, and physics, specifically through the lens of {\it correspondence principles}. One illustrative example of this is the {\it Poisson summation formula.} We applied this result  to  flat tori, which revealed  that the lengths of closed geodesics on these tori can be detected by listening to certain harmonic frequencies.
Trace formulae also naturally incorporate semiclassical approximation, Bohr-Sommerfeld quantization rules, and other aspects of the correspondence principle. One noteworthy example is the Selberg trace formula, which extends the Poisson summation formula to the non-abelian case.
Moreover, trace formulae have been shown to have intriguing connections to the Riemann hypothesis, a famous problem in mathematics that concerns the distribution of prime numbers. By exploring these connections, researchers hope to gain new insights into both spectral geometry and number theory more broadly.

\medskip

 Let us now briefly discuss the {\it wave trace}, its singular support, and its relation  with the  length spectrum, which we  express as a duality
\[
\mathbf{Spectrum} \;\leftrightarrow  \mathbf{Length\ Spectrum}.
\]
The \emph{heat trace}
\[
Z(t)=\sum_{j=0}^\infty e^{-t\lambda_j },\qquad t>0,
\]
is a smooth function. A more delicate spectral invariant is the \emph{wave trace}, which we denote by
\begin{equation}
W(t)\;:=\;\sum_{j=0}^\infty \cos\!\big(t\,\sqrt{\lambda_j}\big)\;=\;\tfrac12 \sum_{j=0}^\infty e^{\pm \, it \sqrt{\lambda_j}}.
\end{equation}
Although the defining series diverges pointwise for real $t$, it is well-defined as a {\it tempered distribution} on $\mathbb{R}.$ Its singularities show the geometry directly, while the expansion of $Z(t)$ near $t=0$ sees only local invariants. For example,  its \emph{singular support} records lengths of closed geodesics.  Let us give an example. Consider again the circle of perimeter 1. Then
 $$ W(t) = \sum_{k \in \mathbb{Z}} e^{2 \pi i k t}.  $$
 Now the Poisson summation formula shows that we have the equality of the distributions
$$\sum_{k \in \mathbb{Z}} e^{2 \pi i k t} = \sum_{k \in \mathbb{Z}} \delta(t-k).$$
Clearly the singular support of the right side is the set of integers, that is, $0$ and the lengths of the closed geodesics of the circle, with their negatives.

\medskip 

For our next example, let $M=\mathbb{R}^m/\Gamma$ be a flat torus defined by a lattice $\Gamma \subset \mathbb{R}^m$.  The Laplace eigenvalues are given by $4\pi^2\|k\|^2$ for $k\in\Gamma^*$, where  $\Gamma^*$ denotes the dual lattice, and
\begin{equation*}
W(t)\;=\;\sum_{k\in\Gamma^*}\cos\!\big(2\pi t\,\|k\|\big).
\end{equation*}
Again, applying Poisson summation on $\Gamma^*$ shows that singularities of the wave trace occur exactly at the lengths of nonzero lattice vectors in $\Gamma$, i.e.\ at the lengths of closed geodesics, at their negatives, and at $0$. 
 In summary, at least for flat tori, we see that the singular support of the wave trace shows the length spectrum directly, while the expansion of the heat trace near $t=0$ sees only local invariants, here the volume.

\medskip

In general,  let  $L$ denote the length spectrum of $(M,g)$ (lengths of closed geodesics, counted with multiplicity).  Then by results of Duistermaat-Guillemin and  Colin de Verdi\`ere, we have 
\begin{equation*}
\mathrm{sing\,supp}\,W(t)\;\subset\;\{\pm L\}\cup\{0\}.
\end{equation*}
The singularities of $W(t)$ at nonzero times come from the sets of periodic points of the geodesic flow in the unit tangent bundle, and lie at their periods. Under suitable nondegeneracy conditions, the {\it Duistermaat-Guillemin trace formula} gives the leading singularity of the half-wave trace $\sum_j e^{-it\sqrt{\lambda_j}}$, whose real part is $W(t)$, at a primitive closed geodesic $\gamma$ of length $\ell_\gamma$:
\begin{equation*}
\sum_{j=0}^\infty e^{-it\sqrt{\lambda_j}}\;\sim\;A_\gamma\,(t-\ell_\gamma-i0)^{-1}+\text{ smoother terms,}
\end{equation*}
where $A_\gamma$ depends on the period, the linearized Poincar\'e map and the Maslov index of $\gamma$.

\medskip 

{\it Egorov's theorem}  provides yet another strong link between classical and quantum mechanics. It expresses the link between quantum and classical
time evolution of observables. Let $H(x,\xi)$ be a smooth classical 
Hamiltonian with Weyl quantization $\hat H = \mathrm{Op}_\hbar(H)$, 
and let $U_t = e^{-\tfrac{i}{\hbar}t\hat H}$ denote the quantum 
propagator. If $a(x,\xi)$ is a classical observable with 
quantization $\hat A = \mathrm{Op}_\hbar(a)$, then one has the 
approximate relation
\[
U_t^* \, \hat A \, U_t \;\approx\; \mathrm{Op}_\hbar(a \circ \Phi_t),
\]
where $\Phi_t$ is the Hamiltonian flow generated by $H$ on phase space.
In words, conjugating a quantum observable by the unitary evolution 
$U_t$ corresponds, up to errors of order $O(\hbar)$, to evolving its 
classical symbol along the Hamiltonian flow. This provides a precise 
formulation of the correspondence principle: quantum dynamics mirrors 
classical dynamics in the semiclassical limit.

\medskip 

Finally, let us mention the {\it Gutzwiller trace formula} at the interface of quantum and classical mechanics\endnote{Gutzwiller, M. C. (1990). {\it Chaos in Classical and Quantum Mechanics.} New York: Springer-Verlag. See also: Gutzwiller, M. C. (1971). {\it Periodic Orbits and Classical Quantization Conditions.} Journal of Mathematical Physics, 12(3), 343-358.}.  Mirroring the Duistermaat-Guillemin picture, the Gutzwiller trace formula  can be thought of as a bridge between the ``quantum spectrum” of an operator like the Laplacian (its eigenvalues) and the ``classical dynamics” of the geodesic flow on the manifold. It expresses the oscillatory part of the spectral density as a sum over all periodic classical trajectories, where each term involves the length of the orbit, its stability properties, and a phase coming from the action integral (plus a Maslov index correction). In this way, the formula tells us that just as the Poisson summation formula, as we saw above,  links the spectrum of the Laplacian on a flat torus to its length spectrum, a similar but more complicated correspondence holds in the semiclassical regime for general chaotic systems. For chaotic geodesic flows, the Gutzwiller formula is not an exact identity but an asymptotic approximation, yet it provides striking predictions: spectral fluctuations in quantum systems ``remember” the classical periodic orbits, even in systems with 
no obvious symmetries\endnote{A common semiclassical form of the \emph{Gutzwiller trace formula} is  
\[
d(E) \;=\; \bar{d}(E) \;+\; \frac{1}{\pi \hbar} \, \Re \sum_{p} \, T_p \sum_{r=1}^\infty 
\frac{1}{\sqrt{\left|\det\!\left(M_p^{\,r} - I\right)\right|}} 
\; \exp\!\left[ \frac{i}{\hbar} \, r S_p(E) - i \frac{\pi}{2} r \mu_p \right],
\]
where:
\begin{itemize}
    \item $d(E)$ is the {\it density of states} at energy $E$.
    \item $\bar{d}(E)$ is the  {\it smooth (Weyl) part} of the density of states, coming from the average phase-space volume.
    \item The sum runs over {\it primitive periodic orbits} $p$ of the corresponding classical Hamiltonian system, and over their {\it repetitions} $r \geq 1$.
    \item $T_p$ is the {\it primitive period} of the orbit $p$.
    \item $S_p(E) = \oint_{p} \mathbf{p} \cdot d\mathbf{q}$ is the {\it classical action} along $p$ at energy $E$.
    \item $M_p$ is the {\it monodromy (stability) matrix} of the Poincar\'e map, describing the linearized motion transverse to the orbit within the energy surface, and $\det(M_p^{\,r} - I)$ measures its instability.
    \item $\mu_p$ is the {\it Maslov index}, a topological phase associated with caustics along $p$.
    \item $\hbar$ is the reduced Planck constant, and $\Re$ denotes taking the real part.
\end{itemize}

In words, the Gutzwiller trace formula expresses quantum spectral fluctuations as an oscillatory sum over  {\it classical periodic orbits} of the corresponding chaotic system. 
The smooth term $\bar{d}(E)$ accounts for the mean level density (Weyl law), while each periodic orbit contributes an oscillatory term whose amplitude depends on its stability and whose phase is given by its classical action and Maslov phase. 
This is a key bridge between quantum mechanics and classical chaos, and a cornerstone of semiclassical quantization in systems without complete integrability.}.

\section{The spectrum of  the quantum sphere}
The scale corresponding to an ideal musical  instrument can be guessed by looking at a guitar.  
\begin{center}
\centering
\includegraphics[scale=0.3]{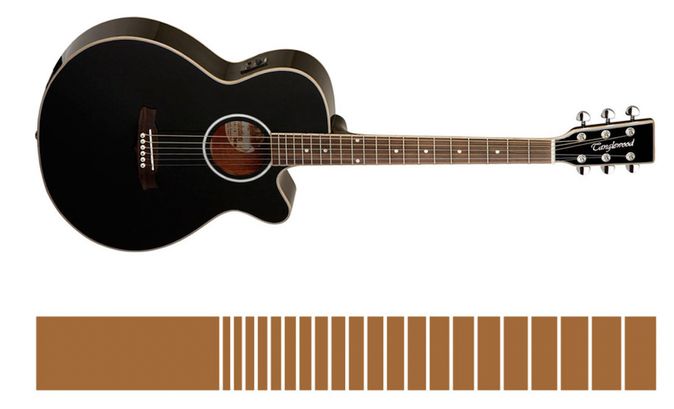}\\
\smallskip 
\end{center}
The frets of a guitar are positioned according to a precise mathematical principle: they divide the vibrating length of the string in such a way that the frequencies produced form a geometric progression. More precisely, the ratio between the frequencies of two successive semitones is the twelfth root of~2:
\[
r = 2^{1/12}.
\]
This reflects the principle of \emph{equal temperament}, which divides an octave—a doubling of frequency—into 12 equal parts on a logarithmic scale. If an open string (not pressed at any fret) produces a fundamental frequency~$f_0$, then pressing the string at the $n$th fret yields a frequency
\[
f_n = f_0 \cdot 2^{n/12}.
\]
Since the frequency is inversely proportional to the vibrating length of the string, the vibrating length is shortened by a constant factor of $2^{-1/12}$ at each fret.

\medskip 

On the physical instrument, this results in the frets being spaced according to a geometric progression: the distances between successive frets become progressively \emph{smaller} as one moves \emph{towards the body of the guitar}—that is, towards higher pitches and shorter vibrating lengths. This geometric shrinking of fret intervals is clearly visible in the above diagram.

\medskip 

Below the guitar is a sequence of rectangles whose widths correspond to the successive vibrating lengths of the string. Each step represents a semitone, and each rectangle is $2^{-1/12}$ times as wide as the previous one. After 12 steps, the vibrating length has been halved, corresponding to a pitch one octave higher.

\medskip 

Interestingly, the twelfth root of~2 is numerically close to the nineteenth root of~3, a coincidence that reflects the subtle interplay between arithmetic and musical consonance. This proximity underlies some of the deep connections between musical scales and number theory.
\vspace{1em}

It is natural to ask whether there exists a geometric space~$X$ whose spectral properties reflect this idealized musical scale, and which also possesses a high degree of symmetry. Since the frequencies in the equal-tempered scale grow exponentially, any space~$X$ whose spectrum matches this behavior must have a ``dimension'' that is smaller than any positive real number. In particular, such a space cannot be described within the framework of ordinary (commutative) manifolds.

\medskip 

Remarkably, the Podleś quantum sphere~$S_q^2$, which depends on a deformation parameter~$q \in (0,1)$ and is a fundamental example\endnote{The quantum sphere $S_q^2$ was introduced by Piotr Podleś in: \textit{Quantum spheres}, Lett. Math. Phys. \textbf{14} (1987), 193-202.} of a noncommutative space with the highest degree of symmetry as a homogeneous space of a quantum group,  is an excellent candidate when one takes $q = 2^{-1/12}$. For this specific value, the spectral structure of the quantum space aligns naturally with the frequencies of the equal-tempered musical scale, suggesting a deep and perhaps surprising compatibility between noncommutative geometry and the arithmetic of sound\footnote{Although the present construction involves a quantum sphere and a spectral structure encoding musical intervals, it bears no direct connection to the ancient notion of the \emph{music of the spheres}, which referred to a symbolic harmony attributed to the motions of the celestial bodies in Pythagorean and Platonic cosmology.}.

\medskip 

Let us fix a real parameter   $0 < q < 1. $ 
The  Dirac operator $D$ of the quantum sphere $S_q^2$ has the eigenvalues $\pm \left[\ell+\frac{1}{2}\right]$, with multiplicity $2\ell +1$, for $\ell \in \frac{1}{2}+\mathbb{N}$, where 
$$\left[\ell+\frac{1}{2}\right]=\frac{q^{-\ell+\frac{1}{2}}\left(1-q^{2\ell+1}\right)}{1-q^2}=\frac{q^{-\ell-\frac 12}-q^{\ell+\frac 12}}{q^{-1}-q}.$$
Note that these eigenvalues grow exponentially fast. This indicates that the quantum sphere is a zero-dimensional space. For  $q=2^{-1/12}$  the  spectrum of  $S_q^2$ is shown below and becomes indistinguishable from the musical scale in the ultraviolet.
\begin{center}
\includegraphics[scale=1]{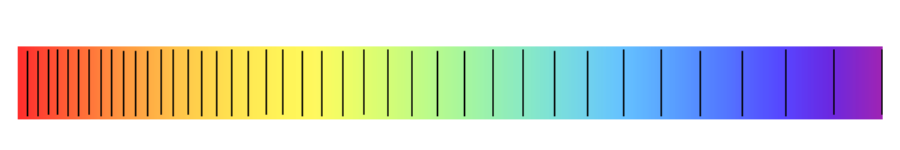}
\end{center}
The detailed spectral analysis of the standard Podleś sphere, particularly in the context of the heat trace and spectral action,  has been done by M. Eckstein, B. Iochum, and A. Sitarz.\endnote{See M. Eckstein, B. Iochum, and A. Sitarz, \textit{Heat Trace and Spectral Action on the Standard Podleś Sphere}, \textit{Commun. Math. Phys.} \textbf{332} (2014), 627-668. \texttt{DOI:} \texttt{10.1007/s00220-014-2054-5}.}
The spectral $\zeta$-function $\zeta_{D}(s):=\operatorname{Tr}|D|^{-s}$ of the quantum sphere is
\begin{equation*}
\zeta_{D}(s)=4\left(1-q^2\right)^s \sum_{k=0}^{\infty}(k+1) \frac{q^{k s}}{\left(1-q^{2(k+1)}\right)^s}, \  \  \Re(s)>0.
\end{equation*}
It admits a meromorphic continuation to the whole complex plane given by 
$$
\zeta_{D}(s)=4\left(1-q^2\right)^s \sum_{n=0}^{\infty} \frac{\Gamma(s+n)}{n!\Gamma(s)} \frac{q^{2 n}}{\left(1-q^{s+2 n}\right)^2}.
$$
All poles of $\zeta_D(s)$ are of the second order, located at the complex points
\begin{equation*}
-2k + i\frac{2\pi}{\log{q}}m, \  \  k \in \mathbb{N}, \  \  m \in \mathbb{Z}.
\end{equation*}
This displays the subtlety of the notion of dimension in noncommutative geometry.

\section{Spectrum: the evolution of a concept}
\begin{quote}

{\it ``So when I entered mathematics in the 1950s, what were the remarkable
things that had just happened? One of the things that struck me the
most was Gelfand's theory of normed algebras. This dictionary between
commutative algebras with involution, with a small condition on the norms, and\,\dots, a condition
that seemed very innocent but which led  to this
normed algebra being the algebra of continuous functions on a compact
space, and formidable theorems from my youth such as the spectral
decomposition of Hermitian operators, things like that,  resulted almost
immediately.

So, this kind of dictionary has always pleased me greatly in math,
and there have been more and more of them as I have progressed.''}\\
---Jean-Pierre Serre\footnote{Serre, Jean-Pierre. ``Plaisir des math\'ematiques."  (The joy of mathematics.) Lecture at the Institut Henri Poincaré, Paris, France, September 2026. Delivered on the occasion of his 100th birthday.}

\end{quote}

In the preceding chapters, we traced the historical development of the  concept of the {\it spectrum} as it emerged and evolved across both physics and mathematics over several centuries. This  journey began with Newton, who first coined the term {\it spectrum} to describe the fan of colors produced when sunlight is dispersed through a 
prism,   a seminal observation that marked the beginning of the scientific study of the spectrum and laid the groundwork for modern optics. Since then, the idea of the spectrum has undergone profound generalizations, ultimately becoming a central organizing concept  not only in physics, particularly in quantum mechanics and spectroscopy, but also in areas of pure mathematics such as functional analysis, operator theory, and noncommutative geometry.
Before proceeding further, let us pause to highlight a few of the key conceptual milestones in this evolution.

\medskip 

In the early 19th century,  scientists like Fraunhofer observed  dark lines in the solar spectrum (now known as {\it absorption lines}) and bright lines in the spectra of flames, such as those produced by sodium salts ({\it emission lines}). These observations differentiated absorption and emission spectra and marked the beginning of modern spectroscopy. By the mid-19th century, Bunsen and Kirchhoff's meticulous work with these spectra led to the creation of spectroscopy as a systematic science. This breakthrough revolutionized fields like astronomy, physics, and chemistry, by providing tools to analyze the composition of stars, detect elements, and study atomic structures.

\medskip 

The discovery of numerical regularities in spectral line frequencies by Balmer and its later generalization by Rydberg posed a profound challenge to physics. These regularities called for a theoretical framework that could explain the underlying dynamics of spectral patterns. Planck's revolutionary concept of energy quantization, which he later described as an ``act of desperation," emerged as a direct response to the failure of classical physics to explain blackbody radiation. This crucial  insight not only resolved long-standing problems but also served as the cornerstone for the development of quantum mechanics in the 1920s.

\medskip 
The quantization of energy ultimately transformed physics, leading to the creation of quantum field theory and fundamentally reshaping our understanding of the microscopic world. The spectrum, once a simple observation of color, became a gateway to some of the deepest and most profound theories in science, bridging the gap between classical and quantum perspectives  and unlocking the secrets of the universe.

\medskip 
In the realm of mathematics, as we saw earlier in this chapter, the study of  the spectrum of linear operators began around 1900, without any apparent connections to the spectra studied by physicists. Even though the concept of eigenvalues and eigenvectors of matrices had already been extensively developed  and used in the 19th century, it was mostly an algebraic theory and did not require analytical tools. Hilbert's work on spectral theory, which emerged in the first decade of the 20th century, provided a permanent place for the word  spectrum in mathematics. His celebrated {\it spectral theorem}, initially formulated for compact selfadjoint operators and later extended to all bounded selfadjoint operators, represented a significant generalization of the matrix spectral theorem to infinite dimensions. Unbeknownst to Hilbert and his contemporaries, their work on spectral theory  would eventually prove crucial for a rigorous formulation of quantum mechanics, and in fact this  brought the two uses of the word ``spectrum" much closer to each other, to the point where they became almost interchangeable. 

\medskip 
Two individuals who made particularly noteworthy contributions to the interplay between spectrum and geometry were Hermann Weyl and John von Neumann. Weyl, while addressing a question posed by Lorentz, uncovered a profound relationship between the growth of eigenvalues of the Laplacian for boundary value problems in Euclidean domains and the volumes of those domains. This pioneering work in 1911  laid the groundwork for the field of spectral geometry, which has since become a cornerstone in both mathematics and physics, with applications ranging from quantum mechanics to number theory.

\medskip 

In 1927, John von Neumann recognized the need for a rigorous mathematical foundation for quantum mechanics. He focused on operators (both bounded and unbounded) on Hilbert spaces, which are central to the theory. Von Neumann introduced a precise definition of selfadjoint unbounded operators, and  formulated a spectral theorem for  these operators. This theorem provided the mathematical framework necessary to interpret quantum observables and their spectra. His seminal work culminated in the publication of his groundbreaking 1932 book, {\it Mathematische Grundlagen der Quantenmechanik}, which remains a foundational text in the field even today. 
These contributions by Weyl and von Neumann not only deepened the understanding of the relationship between spectra and geometry but also established the mathematical tools and concepts that underpin much of modern theoretical physics.

\medskip 

The last  episode in the  story  of spectrum in mathematics  began with the work of Israel Gelfand (1913-2009), a Soviet mathematician who made significant contributions to functional analysis at the start of his long career, beginning  in the 1930s. Around the same time, an American mathematician, Marshall Stone (1903-1989),  was working on functional analysis as well and also on Boolean rings and their spectra.  Gelfand and Stone both developed duality theorems connecting certain classes of  commutative algebras to appropriate classes of topological spaces.   Let us briefly remind ourselves of the work of Gelfand. 

\medskip 

In his D.Sc. thesis (1938), after a first thesis under the renowned Russian mathematician Andrey Kolmogorov, Gelfand extended the concepts of Fourier duality and Fourier transform from topological groups to Banach algebras, which were a suitable class of topological algebras for him. He introduced the so-called {\it Gelfand spectrum}, denoted Spec$(A)$, of a commutative unital complex Banach algebra $A.$ It  is the set of maximal ideals of $A$ or, equivalently, the set of characters $\chi: A \rightarrow\mathbb{C}$ of $A$.  A character, by definition,  is a nonzero  algebra homomorphism from $A$ to $\mathbb{C}$. The Gelfand spectrum inherits a topology that is compact and Hausdorff.
 Using a slightly more modern language than what was available at the time,  we can say that in Gelfand's hands, spectrum gained a new life and became a contravariant functor that maps the category of commutative unital complex Banach algebras to the category of compact Hausdorff spaces. We denote this association by 
$$A\rightsquigarrow\text{Spec}(A).$$
 Spectrum is a functor essentially because a unital algebra homomorphism $f: A\rightarrow B$ defines a continuous map $f^*:\text{Spec}(B)\rightarrow\text{Spec}(A)$ by sending a maximal ideal in $B$ to its inverse image under $f$ in $A$. 
To see that the Gelfand spectrum extends the older idea of spectrum of an operator, let $P$ be a single (bounded) selfadjoint operator on a Hilbert space, and let $A$ denote the unital $C^*$-algebra generated by $P$. It can be shown that Spec$(P)$ = Spec$(A)$.

\medskip 

We have a functor in the opposite direction which is in fact much easier to define.  To a compact Hausdorff space $X$ we associate  the  commutative Banach algebra of continuous complex-valued functions on $X$
$$ X  \rightsquigarrow C(X),$$ 
and to a continuous map $f: X \to Y$ we associate the pullback homomorphism  $f^*: C (Y) \to C(X)$. It is fairly easy to see that the spectrum of $C(X)$ is $X$ itself. Thus the Gelfand spectrum recovers the set of points of a compact Hausdorff topological space and its topology. To analyze the relation between $A$ and the algebra of continuous functions on its spectrum, Gelfand introduced a far-reaching generalization of the Fourier transform which is  now called  the {\it Gelfand transform.}
The Gelfand transform is a map of algebras 
$$A \to C(\text{Spec} (A)).$$ The setting is so nice and functorial that   a moment's thought shows how to define this transform. In fact an element 
$a\in A$ is mapped to the function on the spectrum which sends a character $\chi$ to $\chi (a)$, the evaluation of $\chi$ on $a$.

\medskip

An early application of Gelfand's  spectral theory of Banach algebras was his remarkably simple proof of a rather hard theorem of Fourier analysis, namely Wiener's $1/f$ theorem: let $f$ be a   periodic function on the interval $[0, \,1]$ whose Fourier series is in $\ell^1 (\mathbb{Z})$.  If $f$ is nowhere zero, then the Fourier series 
of its inverse $1/f $ is also in $\ell^1 (\mathbb{Z})$. Gelfand's proof of Wiener’s theorem uses the framework of Banach algebras, by noticing that  periodic functions on $[0, \, 1]$ with absolutely convergent Fourier series form  a Banach algebra under pointwise multiplication. This is known as the Wiener algebra. 
The Gelfand transform identifies the Wiener algebra with a subalgebra of the algebra of continuous functions on its maximal ideal space, which is the unit circle. Since the function never vanishes on the circle, its Gelfand transform avoids the origin, and therefore zero does not belong to its spectrum. By the general spectral theory of commutative Banach algebras, this is precisely the condition for an element to be invertible. Consequently, the function is invertible in the Wiener algebra, and its inverse again has an absolutely convergent Fourier series.

\medskip

 Soon after his original work on Banach algebras  in the  late 1930s,  around 1943 Gelfand in collaboration with Mark Naimark (1909-1978) went on to show that for a large class of commutative Banach algebras, called (commutative) $C^*$-algebras, the Gelfand transform  defines an isometric $^*$-algebra isomorphism. In fact a major insight of Gelfand and Naimark was to identify this class of Banach algebras in simple terms, namely for all elements $a$ in the algebra,  
$$ ||aa^*|| = ||a||^2 \quad  \text{and}\,  \quad 1+ a^* a \,\,\,   \text{is invertible.}$$
Later  it was realized that the second condition follows from the first  one. 
Thus the whole thing can be cast in simple algebraic terms  as the so-called $C^*$-identity  
$$ ||aa^*|| = ||a||^2$$
for all $a \in A$. Among all Banach $^*$-algebras, the $C^*$-identity is precisely the condition that makes the norm an intrinsic spectral invariant  and allows the abstract algebra to be recovered completely as an algebra of continuous functions in the commutative case.\endnote{Gelfand, I. M. and  Naimark, M. A. (1943). ``On the imbedding of normed rings into the ring of operators in Hilbert space." Matematicheskii Sbornik, 12(2), 
197-213.}  Thus, taken together, 
these two functors, the functor of spectrum and the functor of continuous functions, are inverse to one another and   define an  anti-equivalence of categories:\endnote{
Unlike in the compact case, there is no universally  accepted choice of morphisms in the noncompact setting. Depending on the intended applications, one may work with proper continuous maps, or arbitrary  continuous maps. These choices lead to slightly different categorical formulations of Gelfand duality.
The simplest extension  is obtained by restricting to proper continuous maps. Recall that a continuous map between locally compact Hausdorff spaces is called \emph{proper} if the inverse image of every compact set is compact. This condition is precisely what ensures that pullback  preserves  functions vanishing at infinity.  
Motivated by this observation, we shall call a $^*$-homomorphism
\[
\varphi:A\longrightarrow B
\]
between (not necessarily unital) $C^*$-algebras \emph{proper} if it
maps approximate units of $A$ to approximate units of $B$.  This is
equivalent to the standard notion of a {\it nondegenerate}
$^*$-homomorphism, where a $^*$-homomorphism of $C^*$-algebras $  \varphi:A\longrightarrow B$ 
is called \emph{nondegenerate} if
\[
\overline{\varphi(A)B}=B.
\]
With these definitions, Gelfand duality takes a  particularly
symmetric form. Let $\mathbf{LCHaus}_{\rm prop}$ denote the category of locally compact Hausdorff spaces with proper continuous maps, and let $\mathbf{CommC^*_{\rm prop}}$ denote the category of commutative $C^*$-algebras with nondegenerate $^*$-homomorphisms. Then the correspondence
\[
X\longmapsto C_0(X),
\qquad
f\longmapsto f^*
\]
defines a contravariant functor
\[
\mathbf{LCHaus}_{\rm prop}
\longrightarrow
\mathbf{CommC^*_{\rm prop}},
\]
which is an anti-equivalence of categories. Equivalently, every commutative $C^*$-algebra is of the form $C_0(X)$ for a unique locally compact Hausdorff space $X$, and 
every  proper  $^*$-homomorphism is uniquely induced by a proper continuous map.}

\begin{equation} \label{GN2}
\{ \mbox{\bf compact  Hausdorff spaces} \} \simeq\{
\mbox{\bf commutative 
unital 
$C^\ast$-algebras} \}^{op}.
\end{equation}

In their seminal work, Gelfand and Naimark established a second groundbreaking result: every \( C^* \)-algebra can be represented as a norm-closed subalgebra of the algebra of bounded operators on a Hilbert space. Their approach, inspired by the concept of the left regular representation in group theory and adapted to the Hilbert space setting, became a cornerstone of operator algebra theory. This method, now known as the GNS (Gelfand-Naimark-Segal) construction, remains one of the most influential techniques in the field.

\medskip  

The above duality between compact spaces and commutative $C^*$-algebras may at first appear rather abstract. In reality, however, it belongs to a much broader mathematical phenomenon. Engineers, physicists and mathematicians routinely replace one object by a dual object that encodes the same information in a different language. Fourier duality (time and frequency), Pontryagin duality (locally compact abelian groups and their characters), Stone duality (Boolean algebras and Stone spaces), and Gelfand duality (compact spaces and commutative $C^*$-algebras) are among the most beautiful examples of this principle. The language changes, but the information does not. Duality is the art of viewing the same mathematical reality from two complementary perspectives. Let us give a few other examples in the remainder of this section. 

\medskip

 Consider {\it signal processing}   in  electrical engineering.  A signal may originally be represented in space or time variables, but then can be decomposed   in terms of its frequency components. This is what  the  Fourier transform $f \to \hat{f}$ does for us.  We saw  a related version of this time-frequency duality when we were discussing the spectrum of  flat tori in Section \ref{MilnorTori}.   There we passed from a lattice $\Gamma$ to its reciprocal lattice $\Gamma^*$ in order to  label  the points in the spectrum of the Laplace  operator for the flat torus $\mathbb{R}^m/\Gamma$.

\medskip

\medskip 

\begin{figure}[H]
\begin{center}
\includegraphics[scale=0.2]{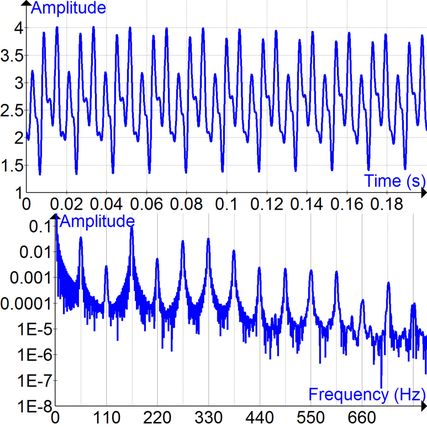}
\caption{Fourier transform of the time signal from the open A string of a bass guitar (55 Hz).  Source: Wikipedia.}
\end{center}
\end{figure}

\medskip
In  \( p \)-adic geometry, Gelfand's spectrum finds a natural  refinement  in the  {\it Berkovich spectrum}  of  {\it non-archimedean Banach algebras}, providing a richer and more geometric framework for $p$-adic analytic geometry.  
The Berkovich spectrum provides a  non-archimedean analogue of analytic spaces, resolving the issue of disconnectedness in classical $p$-adic geometry. Introduced by  Vladimir Berkovich\endnote{Berkovich, Vladimir G. (1990), Spectral theory and analytic geometry over non-archimedean fields, Mathematical Surveys and Monographs, vol. 33, Providence, R.I. American Mathematical Society. See also: Baker, Matthew; Rumely, Robert (2010), Potential theory and dynamics on the Berkovich projective line, Mathematical Surveys and Monographs, vol. 159, Providence, R.I. American Mathematical Society.}, 
it is a foundational tool in  non-archimedean analytic geometry.  Let us explain    the underlying idea.

\medskip 

Let $(K, |\cdot|)$ be a complete non-archimedean field, such as $\mathbb{Q}_p$ with its  $p$-adic norm.  
A \emph{Banach $K$-algebra} $A$ is a unital $K$-algebra equipped with a complete submultiplicative norm $\|\cdot\|$ satisfying $\|1\|=1$.  
As we saw earlier, in the complex (archimedean) case, the \emph{Gelfand spectrum} of $A$ is usually defined as the set of nonzero algebra homomorphisms $A \to \mathbb{C}$.  
Over a non-archimedean field, this naive spectrum is often too small and is totally disconnected.  
Berkovich’s construction enlarges this set to obtain richer topological and geometric properties.
The \emph{Berkovich spectrum} $\mathcal{M}(A)$ is the set of all bounded multiplicative seminorms
\[
|\cdot|_x : A \longrightarrow \mathbb{R}_{\ge 0}
\]
which extend the given absolute value on $K$.  
In other words, for each $x \in \mathcal{M}(A)$:
\begin{itemize}
\item $|f+g|_x \le \max\{|f|_x, |g|_x\}$ (non-archimedean triangle inequality),
\item $|fg|_x = |f|_x \, |g|_x$ (multiplicativity),
\item $|a|_x = |a|$ for all $a \in K$ (extension property),
\item there exists $C > 0$ such that $|f|_x \le C \, \|f\|$ for all $f \in A$ (boundedness).
\end{itemize}
$\mathcal{M}(A)$ is given the weakest topology for which the functions
\[
x \mapsto |f|_x
\]
are continuous for all $f \in A$.  
Berkovich proved that $\mathcal{M}(A)$ is \emph{compact} and \emph{Hausdorff}.

\medskip 

When $K = \mathbb{C}$, with the ordinary triangle inequality, the multiplicative seminorms are the $f\mapsto|\chi(f)|$ given by evaluation at maximal ideals (Gelfand-Mazur).  
In the non-archimedean case, the Berkovich affine line of the example that follows contains these ``classical'' points densely, but also includes generic points capturing limiting behaviors, giving a path-connected space, as are other connected spaces of this kind.

\medskip

To give an example,  consider the {\it affine line}   over $K$. Its Berkovich version, the Berkovich affine line $\mathbb{A}^{1,\mathrm{an}}_K$, is the set of all multiplicative seminorms on 
$A = K[T]$ extending the absolute value of $K$, with no norm on $A$ and no boundedness condition, the topology being defined as above.  
It contains points corresponding to closed disks in $K$ of any radius, as well as more exotic points. When $K$ is algebraically closed, such as $\mathbb{C}_p$, the completion of an algebraic closure of $\mathbb{Q}_p$, the points given by closed disks are of types I, II and III in Berkovich's classification, according as their radius is $0$, lies in $|K^\times|$ or not, and the exotic ones, given by nested sequences of closed disks with empty intersection, are of type IV.  The points of $\mathbb{A}^{1,\mathrm{an}}_K$   consist of:
\begin{itemize}
    \item {\it Classical Points:} Seminorms \( f \mapsto |f(x)| \) for \( x \in K \).
    \item  {\it Gauss Norms:} Given, for the closed disk of center \( a \in K \) and radius \( r \in \mathbb{R}_{\geq 0} \), by 
    $x_{a,r}\big(\sum b_i (T-a)^i\big) = \max_i |b_i|\, r^i,  $
    which equals $\sup_{|t-a| \leq r} |f(t)|$ for $f=\sum b_i (T-a)^i$ when $K$ is algebraically closed.
    \item {\it Valuation-Type Points:} Extending classical valuations.
\end{itemize}
The Berkovich affine line $\mathbb{A}^{1,\mathrm{an}}_K$ is locally compact, path-connected, and uniquely arcwise connected. Its natural compactification, the {\it Berkovich projective line}
\[
\mathbb{P}^{1, \mathrm{an}}_K = \mathbb{A}^{1,\mathrm{an}}_K \cup \{\infty\},
\]
has a  ``hyperbolic space" structure  connecting $p$-adic points. The Berkovich spectrum has several key geometric features:
\begin{itemize}
    \item  Hausdorff and  Locally Compact: Unlike $\mathbb{C}_p$, which is not locally compact, Berkovich spaces over it are.
    \item  Path-Connected: Unlike \( \mathbb{Q}_p \), which is totally disconnected, the Berkovich affine line, like other connected Berkovich spaces, forms a continuum.
    \item  Analytic Geometry Framework: Provides a natural framework for defining  non-archimedean analytic spaces and functions.
\end{itemize}

\medskip

 For our next example, let us look at the situation in affine algebraic geometry. The    Gelfand-Naimark   characterization of commutative $C^*$-algebras as algebras  of continuous functions vanishing at infinity on a locally compact Hausdorff space  should be compared with a perfectly similar result in algebraic geometry which was essentially proved by Hilbert much earlier in the late 19th century.
 It  characterizes affine varieties over an algebraically closed field $\mathbb{F}$ in terms of the coordinate ring of the variety, and again can be expressed as an equivalence  of categories
  \begin{equation}  \label{nsz} \{ \text{\bf affine varieties}\} \simeq 
\{\text{\bf finite type 
reduced  algebras}\}^{op}.
\end{equation}
The crucial step in the proof is Hilbert's {\it Nullstellensatz}.  Let us explain all this in some detail. First of all, an {\it affine  variety} (sometimes called an {\it algebraic set}) over
an algebraically closed  field
 $\mathbb{F}$ is  simply a  set  $V$ of solutions of a system of polynomial equations:

\begin{equation*} 
 V= V(I)= \{ z \in \mathbb{F}^n ; \, \, p (z)=0, \quad \forall \, p \in I\}.
 \end{equation*}
Without loss of generality we can assume $I$ is an ideal in the polynomial ring 
$\mathbb{F} [x_1, \dots, x_n]$.
A
morphism between  affine varieties  is simply the restriction of a polynomial map.  It is clear that affine varieties and morphisms
between them form a category. This is the category that appears on the
left-hand side of \eqref{nsz}.
   A {\it reduced algebra}
is a commutative unital   algebra with no nonzero {\it nilpotent elements}, i.e., if $x^n=0$ for
some $n$  then $x=0$. Consider the category of  unital
finitely generated reduced algebras and
  algebra homomorphisms. This is the category that appears on the
right-hand side of \eqref{nsz}.
The equivalence \eqref{nsz} is defined by a  functor  that  associates to a
variety $V\subset \mathbb{F}^n$ its {\it coordinate
ring} $\mathcal{O}[V]$ defined by
$$ \mathcal{O}[V]:= \text{Hom} \,(V, \, \mathbb{F})\simeq  \mathbb{F}[x_1, \dots, x_n]/I(V),$$
where $I(V)$ is the {\it vanishing ideal} of $V$ defined by
$$I(V)=\{p\in \mathbb{F}[x_1, \dots, x_n]; \, \, p(x)=0 \; \quad \mbox{for all}\; \, x\in V\}.$$
Obviously $\mathcal{O}[V]$ is a finite type  reduced algebra. Moreover, given  a morphism of varieties
$f: V \to W$, its pullback defines an algebra homomorphism $f^*:
 \mathcal{O} [W] \to \mathcal{O} [V]$. We have thus defined a
contravariant   functor
$$ V \leadsto \mathcal{O} [V]$$
 from
 affine varieties to finite type  reduced algebras.
One of the classical forms
     of  Hilbert's  Nullstellensatz  states that if $\mathbb{F}$ is algebraically closed and
 $I$  is  a radical ideal, in the sense that if $x^n \in I$ then $x \in I$, 
 then
 $I(V(I))=I$, so that the quotient algebra can be recovered
 as the
 coordinate ring of the variety $V=V(I)$:
 $$  \mathcal{O} [V] \simeq A=\mathbb{F}[x_1, \dots, x_n]/I.$$
 This shows that the coordinate ring functor $V \mapsto \mathcal{O} [V]$ is essentially surjective, which 
 is the main step in establishing  \eqref{nsz}. Showing that the functor is full and faithful is
 much easier.

\medskip

The correspondence between varieties over algebraically closed fields and reduced algebras is  not good enough for the needs of algebraic geometry and its applications to number theory. For example, it is important to be able to work over finite fields and fields that are not algebraically closed, even over rings, and also to allow nilpotent elements to exist.    When Grothendieck  changed his focus from  functional analysis to algebraic geometry around 1955, a burning question in the subject was:  what is a good notion  of space in algebraic geometry?  In a sense algebraic geometers were at the same point where Riemann was  for differential geometry  a century before them.  A first general notion that Grothendieck  found was  that of {\it affine schemes.} And by gluing affine schemes, he defined {\it schemes}  as a general notion of space in algebraic geometry.  This is rather  similar to how Riemann's Mannigfaltigkeiten came to be defined, by gluing open subsets of Euclidean space.

  \medskip 
    Let us see how this works. 
Given a commutative ring $A,$ we can define  a topological space,  denoted  Spec$(A)$,  called
the {\it (prime) spectrum} of $A$. As a set it  consists of all prime ideals of  $A$.   Its topology,  called the {\it Zariski topology,} is  defined as follows: A  set of prime ideals is closed if and only if it is the set of all prime ideals that contain a fixed ideal. It is  more than just a topological space as there is a sheaf of local rings $\mathcal{O}_A$ defined on it. The pair   $(\mbox{Spec}\, A, \mathcal{O}_A)$ is an example of a   so-called {\it locally ringed space},
and
$A \mapsto (\mbox{Spec}\, A, \mathcal{O}_A)$ is a functor called the {\it spectrum functor}.
A  ring homomorphism $f: A \to B$ defines a continuous map $f^*:
\mbox{Spec}\, B \to \mbox{Spec}\, A$ by $f^*(p)= f^{-1}(p)$ for all prime
ideals $p\subset B$. Note that if $I$ is a maximal ideal, $f^{-1}(I)$ is not necessarily maximal.
This is one of the reasons one considers, for arbitrary rings,  the
prime spectrum  and not
the maximal spectrum, which we used  in the case of commutative $C^*$-algebras.
An {\it affine scheme} is a locally ringed space $(X, \mathcal{O})$ such that
$X$ is homeomorphic to $\mbox{Spec} \,A$ for a commutative ring $A$ and $\mathcal{O}$ is isomorphic to
$\mathcal{O}_A$. Thus, with morphisms of locally ringed spaces, the  spectrum functor defines an equivalence of
categories
$$\{\mbox{\bf affine schemes}\} \simeq \{\mbox{\bf commutative rings}\}^{op} .$$
The inverse functor  is given by the {\it global section
functor} that sends an affine scheme  to the ring  of its global
sections.

\medskip

Before concluding this section, let us briefly recall another fundamental equivalence  theorem, the {\it topos–site correspondence},  which, in spirit, bears a close resemblance to the Gelfand duality we discussed above. A fundamental insight in categorical logic and geometry is the  correspondence  between toposes and sites. We have already encountered  both concepts in Chapter~\ref{Language}. Let us recall the definition of the first and give that of the second. A  {\it Grothendieck topos}  can be viewed as a category of sheaves on a site, generalizing classical sheaf theory on topological spaces. More broadly, an  {\it elementary topos}, defined axiomatically as a category with finite limits, exponentials, and a subobject classifier,  can be presented as a  category of sheaves over a site, subject to appropriate conditions.
Formally, a  {\it site}  is a category $\mathcal{C}$ equipped with a  Grothendieck topology  $J$, a structure that specifies how coverings work in $\mathcal{C}$ without reference to points. The category of sheaves $\text{Sh}(\mathcal{C}, J)$ consists of functors $F: \mathcal{C}^{\text{op}} \to \mathbf{Set}$ that satisfy the  sheaf condition with respect to the coverings defined by $J$.
Grothendieck showed that many naturally arising categories, especially in algebraic geometry, can be realized as sheaf categories over a site. 
A theorem of  Giraud   characterizes Grothendieck toposes intrinsically: they are the categories with small colimits, in which coproducts are disjoint and stable under pullback and equivalence relations are effective, and which have a small set of generators.

\medskip 

The concepts of {\it function} and the {\it value} of a function were first introduced in mathematics in the 17th century by Newton and Leibniz to describe curves and other geometric objects as they appear in the Cartesian  coordinate systems,  and also to describe the motion of an object, for example its position as a function of time. Thus the needs of geometry and  mechanics, that is, of mathematics and physics, were behind the introduction of the function concept in the first place. As we saw, there is a parallel story in modern times in the 20th century. The modern quantum-mechanical counterparts of these two concepts of functions and their
values are the notions of an operator and its spectrum.
 In fact the theory of measurements in quantum mechanics postulates
that when a quantum system is in  a given state and  an observable  is measured, one actually finds, randomly,  a point in the  spectrum of
the operator which represents the observable.  This should be compared with  measurements in classical mechanics  where to measure an observable 
one  evaluates  a real-valued function, a 
 classical observable, at a point in the phase space.
These modern notions in fact subsume the classical ones and are capable of  capturing  the reality in a better way. Let us summarize this discussion in the following 
comparison:
\begin{itemize}
\item Classical: The set of {\it values} of a real-valued function $f.$
\item Quantum: The  {\it spectrum} of a selfadjoint operator $D$.
\end{itemize}

\medskip

To give a simple example, 
 let $A=C(X)$ be the algebra of continuous complex-valued functions
on a compact space $X.$ Then it  is easy to see that for any $f\in A$,
$$\mbox{spec} (f) = \{ f(x) ;\; x\in X \},$$
the range of $f$, that is, the set of values of $f$.

\medskip

In conclusion, spectroscopy and  spectral theory, initially developed as separate branches of experimental physics and mathematical analysis, respectively, eventually converged thanks to the groundbreaking discovery of quantum mechanics by Heisenberg and Schr\"odinger. This pivotal development established a profound connection between the two fields, allowing mathematicians' spectral theory to provide a highly accurate explanation for the line spectra observed in atoms and molecules. Through this integration, the intricate nature of matter's spectral properties became illuminated, fostering deeper insights into the fundamental behavior of the microscopic  world.

\medskip

\begin{figure}[H]
\begin{center}
\includegraphics[scale=1]{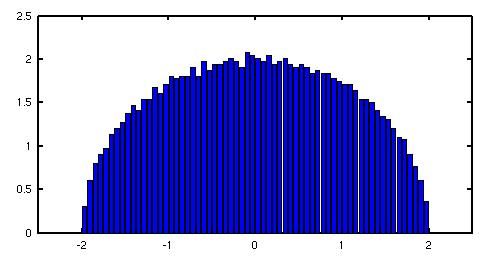}
\caption{Wigner semicircle law}
\end{center}
\end{figure}
The above figure shows the (scaled) eigenvalue distribution of a $3000 \times 3000$ random matrix sampled from a Gaussian unitary ensemble (GUE). As the size of the random Hermitian matrix increases, the distribution of its eigenvalues converges to the \textit{Wigner semicircle law:}
$$
\mu_{\text{sc}}(x) = \frac{1}{2\pi} \sqrt{4 - x^2}, \quad \text{for } |x| \leq 2.
$$
The same distribution  describes the limiting density of eigenvalues for a broad class of  random matrices called {\it Wigner matrices.}

 \newpage
\theendnotes
\setcounter{endnote}{0}

\chapter{John von Neumann}

\label{VNRings}

\section{The universal mind}

\begin{quotation}
\noindent {\it ``When Heisenberg was informed von Neumann    had clarified the difference between an unbounded operator that was a selfadjoint operator and one that was merely symmetric, Heisenberg replied  `Eh? What is the difference?'\,''}\endnote{Quoted in:  {\it John von Neumann: The Scientific Genius Who Pioneered the Modern Computer, Game Theory, Nuclear Deterrence, and Much More},   by Norman Macrae (1992).}
\end{quotation}

\medskip 

In 1926,  at the age of 22,   John von Neumann (1903-1957) graduated as a chemical engineer from the Swiss Federal Institute of Technology  in Zurich. At  the same time he passed his final examinations for his PhD in mathematics in Budapest.
His engineering degree was apparently to please  his father, who wanted his prodigious son to pursue a career in business rather than mathematics.    But von Neumann's passion was for mathematics.  In his PhD thesis,    to deal with Russell's paradox\endnote{ 
In 1901, Bertrand Russell discovered a paradox when he considered the `set of all sets that do not contain themselves.' More precisely, let \( R \) be the set defined as:
\[
R = \{ S \mid S \text{ is a set and } S \notin S \}.
\]
This means that \( R \) is the set of all sets that are \textit{not members of themselves}.
The paradox occurs when we ask:
\begin{center}
    \textit{Is \( R \) a member of itself?}
\end{center}
We encounter the following contradiction:
\begin{itemize}
    \item If \( R \in R \), then by the definition of \( R \), \( R \notin R \), because \( R \) only contains sets that are not members of themselves.
    \item If \( R \notin R \), then by the definition of \( R \), \( R \in R \), because \( R \) contains all sets that are not members of themselves.
\end{itemize}
This leads to a contradiction, showing that the concept of a set containing all sets that do not contain themselves is inherently paradoxical.
Russell's paradox reveals that naive set theory, as conceived by Cantor and others up to that time, which allows sets to be defined too freely, leads to logical inconsistencies. This paradox was fundamental in the development of more rigorous set theories, such as Zermelo-Fraenkel set theory, which avoids such contradictions by imposing restrictions on how sets can be constructed.}
 and to exclude undesirably large sets,  von Neumann introduced two new ideas---the axiom of foundation, also known as the axiom of regularity,  and the notion of class. Von Neumann's early engagement with set theory and mathematical logic left a lasting imprint on his intellectual trajectory and profoundly influenced his later work. Notably, under the influence  of the newly emerging quantum mechanics, he replaced the classical framework of Boolean algebras and the lattice of subsets of a set with a more general and abstract structure: what would later be known as {\it von Neumann algebras}, initially referred to by 
him as {\it rings of operators}, and the corresponding lattice of closed subspaces of a Hilbert space. This transition reflected both the mathematical demands of quantum theory and von Neumann's pursuit of a systematic, algebraic foundation for its formulation.

\medskip 

After completing his PhD, von Neumann went to the University of Göttingen with a Rockefeller Foundation grant to pursue further studies in mathematics under David Hilbert. Von Neumann's doctoral thesis focused on set theory and the foundations of mathematics, topics that Hilbert himself was deeply engaged with throughout the 1920s and 1930s as part of his formalist program to secure the foundations of mathematics. It was therefore natural that Hilbert took a keen interest in von Neumann, and the feeling was mutual.

\medskip 

During the 1920s, Göttingen, particularly its physics department, had become a hotbed for the development of the new quantum mechanics. As we noted earlier, Werner Heisenberg was in Göttingen between 1923 and 1927, first serving as an assistant to Max Born and later as a Privatdozent. Together with Pascual Jordan (1902-1980), Heisenberg organized a seminar aimed at grappling with the challenging questions left unresolved by Bohr's quantum theory.

\medskip 

David Hilbert, ever the curious and universal mind, could not confine his interests solely to the foundations of mathematics. He followed the developments in quantum theory closely, particularly through his connection to Lothar Nordheim, a doctoral student of Max Born. It was well understood in these circles that Bohr's 1913 atomic model was only an intermediate step, a transitional theory in need of replacement by a more fundamental framework.

\medskip 

It was within this intellectually charged environment that von Neumann's interest in quantum mechanics, functional analysis, and operator algebras began to crystallize. His mathematical training, coupled with the influence of the Göttingen school, prepared him to take on the challenge of providing a rigorous and systematic formulation of quantum mechanics, building upon the groundbreaking, but at times ad hoc, developments of Heisenberg, Born, Jordan, Schrödinger, and Dirac. Von Neumann was, as the saying goes, the right person, at the right time, in the right place to bridge mathematics and physics in this foundational  work.\endnote{For  a detailed account of von Neumann's work on quantum mechanics   while in G\"ottingen see: Anthony Duncan. {\it Von Neumann’s 1927 Trilogy on the
Foundations of Quantum Mechanics.
Annotated Translations.}}

\begin{quotation}
\noindent {\it ``In Johnny's early weeks at G\"{o}ttingen in 1926 [...], Heisenberg lectured on the difference between his and Schr\"odinger's theories. The aging Hilbert, professor of mathematics, asked his physics assistant, Lothar Nordheim, what on earth this young man Heisenberg was talking about. Nordheim sent to the professor a paper that Hilbert still did not understand. To quote Nordheim himself, as recorded in Heims's book:  `When von Neumann saw this, he cast it in a few days into elegant axiomatic form, much to the liking of Hilbert.' To Hilbert's delight, Johnny's mathematical exposition made much use of Hilbert's own concept of Hilbert space."}\endnote{See: {\it John von Neumann},  by Norman Macrae (1992).}
\end{quotation}

With von Neumann, the spectral theory of operators on Hilbert spaces reached maturity, marking a significant milestone in mathematics. His work provided an abstract and highly practical formulation that remains relevant and widely used in modern mathematics. Building upon the foundation laid by Hilbert's school in G\"{o}ttingen during the early 20th century, particularly in integral equations and functional analysis, von Neumann synthesized these ideas into a comprehensive abstract theory.
The abstract definition of a Hilbert space, and the general use of the name, can be traced back to von Neumann's groundbreaking work  on quantum mechanics, first published in his series of three papers in 1927, the last two of which founded quantum statistical mechanics on the density matrix, whose entropy Chapter~\ref{EntropyChapter} presents,  and then in his book on the subject in 1932. In addition to his work on spectral theory, von Neumann made significant contributions to the theory of operator algebras, notably the development of {\it von Neumann algebras}.  These contributions laid the groundwork for  further advancements in mathematical physics, a topic we will  discuss  further  in the following sections.

\medskip

  \begin{figure}[H]
\begin{center}
\includegraphics[scale=0.5]{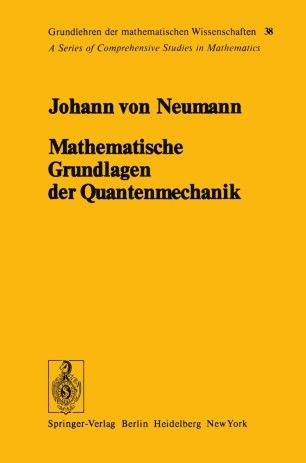}
\end{center}
\caption{The first book on a mathematically rigorous treatment of quantum mechanics: {\it Mathematische Grundlagen der Quantenmechanik} by John von Neumann (1932), cover of a later printing. }
\end{figure}

% \begin{center}
% \centering
% \includegraphics[scale=0.7]{VNComputer.jpeg}\\
% \smallskip 
% \smallskip
% Von Neumann computer was  a blueprint  for  modern computers
% \end{center}

  \begin{figure}[H]
\begin{center}
\includegraphics[scale=0.18]{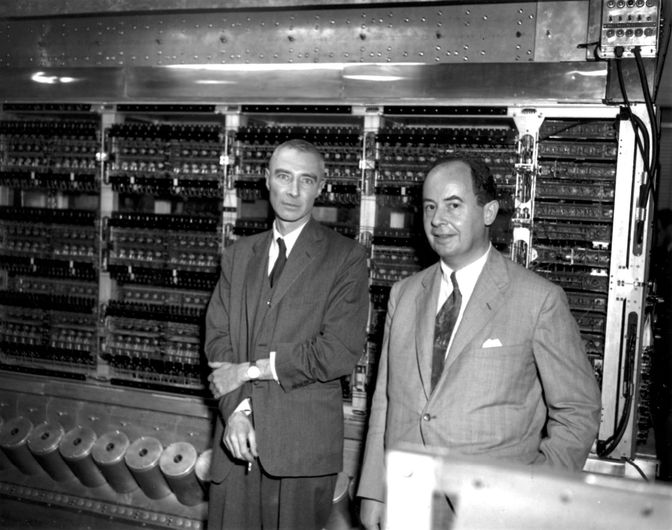}
\end{center}
\caption{Oppenheimer and von Neumann in 1952 (Photo: Alan Richards,  IAS Archive). }
\end{figure}

\medskip 

John von Neumann was a  polymath whose influence stretched far beyond operator algebras and quantum physics. He fundamentally shaped computer science by giving the first written description of the stored-program {\it von Neumann architecture}  for modern digital computers and pioneering numerical analysis. In   game theory and economics, his co-authored {\it Theory of Games and Economic Behavior} (1944) established the field, building on his minimax theorem of 1928 for strategic decision-making. Lastly, his groundbreaking work on  self-reproducing automata and cellular automata  laid theoretical foundations for understanding complexity, self-replication, and artificial life, anticipating later biological discoveries like DNA's role.

To capture the intimidating scale of his intellect, here is an amusing anecdote regarding von Neumann's time at the Institute for Advanced Study (IAS) in Princeton. According to a popular folk description of what would happen when von Neumann was in the audience for a seminar, in the first quarter of an hour, ``everybody understands''; in the second quarter, ``only the specialists in the topic understand''; in the third, ``only the speaker and von Neumann understand''; and in the final quarter, ``only von Neumann understands.''

\section{Dr.  Strangelove?}
The character of Dr. Strangelove in Stanley Kubrick's movie {\it Dr. Strangelove or: How I Learned to Stop Worrying and Love the Bomb}  is often thought to be a composite of several real-world figures, blending scientific brilliance with dark humor and eccentricity. One common speculation is that the character was inspired, at least in part, by John von Neumann,  who, beyond mathematics,  contributed significantly to game theory, computing, and nuclear strategy.
Von Neumann's part in shaping nuclear strategy, which Kubrick's film satirizes, is central to this claim. He was a staunch advocate of a preventive nuclear war during the early Cold War and contributed to the development of strategic deterrence models. His brilliance, combined with his  views on using nuclear weapons, aligns with the intellectual and morally ambiguous persona of Dr. Strangelove.

\medskip 

However, Dr. Strangelove's eccentricities—such as his erratic mannerisms, German accent, and bizarrely comedic tone—point more directly to figures like Wernher von Braun, the German rocket scientist who worked for Nazi Germany before joining the U.S. space program. The character’s flamboyance and exaggerated behavior are also reminiscent of Edward Teller, the ``father of the hydrogen bomb," who was known for his strong personality and advocacy of aggressive defense policies. Both von Neumann and Teller were part of the ``Martians," a group of highly talented Hungarian scientists who emigrated to the United States due to political and anti-Semitic pressures in Europe, von Neumann, who settled in Princeton in 1930, before these pressures became decisive, among them.
They both attended a gymnasium (high school) in Budapest, von Neumann the Lutheran Fasori gymnasium, and Teller, a few years younger, the Minta gymnasium.

Neither Kubrick nor Peter George, the novel's author, ever said on whom Dr. Strangelove was modeled, and the character may well be an amalgamation of real-life scientists and strategists of the era. While von Neumann’s intellectual influence is undeniable, his personal demeanor—practical and sharp rather than flamboyant or peculiar—does not entirely align with Dr. Strangelove's over-the-top character.
While John von Neumann’s strategic theories and role in Cold War nuclear policy may have contributed conceptually to the ideas behind Dr. Strangelove, the character’s eccentric personality seems to draw more heavily from other figures. Von Neumann’s legacy is that of a pragmatic genius, not the eccentric caricature Kubrick brought to life. The claim has merit in terms of thematic inspiration but lacks strong evidence for direct personal modeling.

\medskip 

Beyond his seminal work on rings of operators, to which we now turn, the decade 1930-1940 witnessed von Neumann systematically reconstructing the landscape of functional analysis and mathematical physics. He provided the first axiomatic treatment of complete locally convex vector spaces, establishing the natural topological setting for infinite-dimensional analysis. In the realm of group theory, he proved the uniqueness of the Haar measure on locally compact groups and utilized it to resolve Hilbert’s fifth problem for compact groups (showing that those which are locally Euclidean are Lie groups). Simultaneously, he solidified the mathematical foundations of quantum mechanics by proving the Stone-von Neumann theorem, which asserts the uniqueness of the irreducible representation of the Heisenberg commutation relations (in Weyl form), and by his proof of Stone's theorem characterizing one-parameter subgroups of the unitary group $U(\mathcal{H})$ via the spectral theorem for unbounded selfadjoint operators. This analytic prowess culminated in his proof of the mean ergodic theorem (1932), which established the $L^2$-convergence of time averages for unitary flows, thereby giving a first rigorous result on time averages, which for ergodic flows justifies replacing them by phase averages.

\section{Rings of operators}
\begin{quote}
{\it ``Professor von Neumann conjectured that if a factor pair, $M, M'$, in Hilbert
space were both infinite, then $\frak{H}$ could be expressed as an $L_2$ on the unit square
interval, $M$ would be the operators on $x$ alone, and $M'$  those on $y$ alone."} \\
 --- F. J. Murray\endnote{F. J. Murray, The Rings of Operators Papers, Proceedings of Symposia in Pure Mathematics
Volume 50 (1990).}
\end{quote}

Arguably, the deepest contribution of von Neumann to pure mathematics is the creation of the theory of {\it operator algebras}  and in particular {\it von Neumann algebras.} Let us explain this latter concept first. 
The symmetries of Hilbert space are encoded by unitary operators and they abound because of the uniqueness of the infinite-dimensional Hilbert space $\cH$ with countable basis. Von Neumann algebras are  formed of all bounded operators on $\cH$  respecting a given family of symmetries. In a letter to von Neumann, dated May 1954,  Jacques Dixmier  proposed to call {\it von Neumann algebras} what were  called {\it rings of operators}. The answer of von Neumann to Jacques Dixmier came in June 1954: 
 \begin{quote} {\it ``You and Dr Dieudonn\'e's suggestion on nomenclature is very flattering and I greatly appreciate it, since it expresses your judgment on my contribution."}\endnote{Von Neumann, letter to Jacques Dixmier, June 1954, in {\it John von Neumann: Selected Letters,} Mikl\'os R\'edei (editor), American Mathematical Society (2005), pages 103-106.}
 \end{quote}
  Von Neumann algebras are all obtained as the commutants of subgroups of the group of unitary operators in $\cH$. They form a subalgebra of the algebra $B(\cH)$ 
of all bounded operators on a Hilbert space $\cH$ and crucially they are stable under the anti-linear involution $T\mapsto T^*$ where the adjoint $T^*$ of a bounded operator $T$ is defined as the unique linear operator such that
$$
\langle T^*\xi, \eta\rangle =\langle \xi, T\eta\rangle,\  \  \forall \xi, \  \eta\in \cH.
$$
  In  the finite-dimensional case all von Neumann algebras are isomorphic to direct sums of matrix algebras. 
 In 1929 von Neumann proved the first major result on von Neumann algebras, his celebrated {\it double commutant theorem}. The commutant $\mathcal{M}'$ of a set of bounded operators $\mathcal{M}$ is the set of all bounded operators that commute with every element of 
$\mathcal{M}$. The commutant of any set of operators stable under the involution $T\mapsto T^*$  is a von Neumann algebra. The double commutant theorem states that an involutive subalgebra $\mathcal{M}$ of the algebra of bounded operators in Hilbert space, containing the identity operator, is strongly dense in its  second commutant. It is a von Neumann algebra if and only if  $\mathcal{M}'' =\mathcal{M}.$
Another   early result in the theory is that a commutative von Neumann algebra is isomorphic to the algebra $L^{\infty} (X, \mu)$ of all bounded measurable functions on a measure space $(X, \mu)$, modulo equality almost everywhere, under pointwise multiplication.\endnote{Moreover a result of Dorothy Maharam shows that, assuming that the Hilbert space $\cH$ is separable, all commutative von Neumann algebras without atoms, \ie minimal projections $e=e^*=e^2$, are pairwise isomorphic.}  It  is exactly for this reason that the theory of von Neumann algebras is usually  regarded as noncommutative measure theory.  One can appreciate the power of the `measure' theory side of operator algebras by the following fact: given any bounded Borel function $f:\R\to \C$ and any bounded selfadjoint operator $T=T^*$ on $\cH$, the function $f(T)$ is uniquely defined as the weak limit of polynomials $p(T)$ and moreover the operator algebra formed by these functions is the weak closure of the algebra of polynomials $p(T)$ of $T$  as well as its double commutant. This fact opens the way to the study of general von Neumann algebras, \ie of those operator algebras which contain the identity operator and, besides the stability under the adjoint operation $a\mapsto a^*$, enjoy the equivalent properties of being weakly closed or being equal to their double commutant.

\medskip

The  relevance    of von Neumann algebras owes much to an unexpected  result   by Murray and von Neumann,  dealing with 
the original question  asked by von Neumann, which  was:
$$\text{\it What   is a  subsystem of a quantum system?}$$
 At the level  of Hilbert spaces, to have a subsystem, the simplest guess is to have a tensor product decomposition, a `factorization' of the Hilbert space $\mathcal{H}$  as a tensor product:
$$ \mathcal{H} =\mathcal{H}_1 \otimes \mathcal{H}_2.$$
The physically meaningful quantities are the observables and one is led to   investigate the meaning of such a factorization at the level of operator algebras.
A {\it factor}  is an algebra of operators which has all the obvious properties of the algebra of operators of the form $T_1\otimes 1$ acting in $ \mathcal{H} =\mathcal{H}_1 \otimes \mathcal{H}_2$, for all $ T_1 \in B(\cH_1)$, the algebra of bounded operators on $\cH_1$.  It turns out that a factor has a very simple and natural internal characterization. In fact a von Neumann algebra is defined to be a  factor if its center consists of scalar multiples of the identity operator. 
%Von Neumann's original guess was that, as in the  finite dimensional case, up to algebraic isomorphism, all factors will be isomorphic to $B(\cH)$ for some %Hilbert space 
%$\cH$.
With  his assistant Francis Murray at the Institute for Advanced Study in Princeton, von Neumann    set out to classify  all factors. To their surprise,  what they discovered was that there is indeed a zoo of factors  that are hidden  behind the curtain and they started to lift the curtain. 
\begin{quote}
\noindent {\it ``Another problem which leads immediately to (1) [a formula of the letter not reproduced here] is this: Which rings $\mathcal{M}$ and $\mathcal{N}$ which commutate with each other but may-and will-not be abelian themselves generate $I$ that is fulfill 
$\mathcal{M} \cap \mathcal{N} =I.$
This means in the quantum mechanical slang: How can a mechanical system of observables be split up into two independent parts?
 I originally surmised, that whenever $ \mathcal{M} \cdot \mathcal{M}' =0$\footnote{This notation is not in use any more.  It means  the set-theoretic intersection of $\mathcal{M}$  and  $\mathcal{M}'$. Also, $0$ means the smallest possible von Neumann algebra, namely $\mathbb{C} I$, the scalar multiples of the identity operator. In the letter, $\mathcal{M} \cap \mathcal{N}$ denotes the ring generated by $\mathcal{M}$ and $\mathcal{N}$, and $I$ the largest ring, $B(\mathcal{H})$.} holds, the underlying Hilbert space $\mathcal{H}$  can always be described as (isomorphic to) the space of all functions  $f(x, y)$ of two independent variables $x, y$  (the `finiteness condition' being $\int\!\!\int |f(x,y)|^2\, dx\, dy$ finite, where $dx$  and $dy$ are to be understood in terms of some totally additive measure function of the  $x$ resp.  $y$-space, which may even be discrete), in such a manner, that $\mathcal{M}$ consists of all operators which operate on $x$  alone, and $\mathcal{M}'$  of those which operate on $y$  alone. This surmise was shaken by some results of Murray, whom I
interested in the problem, and now we are able not only to disprove it, but to give an almost complete numeration of all possibilities too. They turn out to be much more interesting and attractive, than  what the  `separation into two independent variables' -case could have been."}\endnote{Von Neumann, letter to Marshall  Stone, March 1935, in {\it John von Neumann: Selected Letters,} Mikl\'os R\'edei (editor), published by the American Mathematical Society.}
\end{quote}

It took them seven years of intensive work with at least four major long papers to arrive at the first step of the classification of factors. 
They discovered unexpected factors  which did not correspond to tensor product decompositions $\cH=\cH_1\otimes \cH_2$ and developed the theory of factors, which they classified into three types.

\begin{itemize}
\item {\bf  Type I:}
The ring is isomorphic to the algebra  of operators in a Hilbert space. 
\item  {\bf  Type II:} The ring  is not of type I but admits a trace.
 \item {\bf  Type III:}  All that remains.
\end{itemize}
Each type is further divided into subtypes as we explain next.  In fact the basis of Murray-von Neumann's classification of factors is the existence, and uniqueness up to scale,  of a {\it  relative  dimension function}  $d$ on the set of projections of a factor $\mathcal{M}$  to $ [0, \infty]$,    which  satisfies  some natural conditions.\endnote{ 
At the heart of the definition of the dimension function are the concepts of {\it projections} and their {\it equivalence} within a von Neumann algebra.
A projection in a von Neumann algebra is a selfadjoint operator $p$ that is idempotent, meaning $p = p^2 = p^*$. Each projection corresponds to an orthogonal projection onto a closed subspace of the Hilbert space on which the algebra acts.
Two projections, $p$ and $q$, in a von Neumann algebra are said to be equivalent (denoted $p \sim q$) if there exists a partial isometry $v$ in the algebra such that $v^*v = p$ and $vv^* = q$. This means that $v$ maps the range of $p$ isometrically onto the range of $q$.
A dimension function on a von Neumann algebra $\mathcal{M}$ is a function $d: \mathcal{P}(\mathcal{M}) \to [0, \infty]$, where $\mathcal{P}(\mathcal{M})$ is the set of projections in $\mathcal{M}$, satisfying the following properties:

\begin{itemize}
    \item {\it Positivity:} $d(p) > 0$ for any non-zero projection $p$, and $d(0) = 0$.
    \item {\it Invariance under equivalence:} $d(p) = d(q)$ if $p \sim q$. This means that equivalent projections have the same dimension.
    \item {\it Additivity:} If $p$ and $q$ are orthogonal projections (i.e., $pq = 0$), then $d(p + q) = d(p) + d(q)$.
    \item {\it Finiteness:} $d(p) < \infty$ if and only if $p$ is finite, that is, equivalent to no proper subprojection of itself.
\end{itemize}
A key result in the theory of von Neumann algebras is that for a factor (a von Neumann algebra with trivial center), a dimension function is unique up to a positive scaling constant.
The range of the dimension function provides the basis for the classification of von Neumann algebras into three main types as we explain in this section.}  When $\mathcal{M}$ is a type I factor,  $d$ reduces to  the  standard dimension function for  closed linear subspaces of a Hilbert space. In general, though, as many examples showed, there is no need for values of $d$ to be  integers.  They showed that the range $\Delta$ of the dimension function $d$, suitably normalized, must be one of the following three   types divided into five groups:

\begin{itemize}

\item Type $\mathrm{I}_n$, with $n=1,2,\dots$, for which
$\Delta=\{0,1,2,\dots,n\}$.

\item Type $\mathrm{I}_{\infty}$, for which
$\Delta=\{0,1,2,\dots,\infty\}$.

\item Type $\mathrm{II}_1$, for which
$\Delta=[0,1]$.

\item Type $\mathrm{II}_{\infty}$, for which
$\Delta=[0,\infty]$.

\item Type $\mathrm{III}_{\infty}$ (Murray and von Neumann's name for type III as a whole), for which
$\Delta=\{0,\infty\}$.

\end{itemize}

In their three  joint papers, Murray and  von Neumann classified factors of type I, and gave many examples of factors of type II, but they could not construct a factor of type III, which is arguably the hardest case. In 1939, von Neumann alone managed to construct a factor of type III. From his letter to Marshall Stone, written before the discovery, and the one to his former student Israel Halperin, written after it, which are quoted below, we get the sense of joy and happiness he felt when he discovered the first example of a factor of type III.

\begin{quotation}

\noindent
{\itshape
``We have constructed lately quite simply examples of cases
$\mathrm{I}_n$, $\mathrm{I}_{\infty}$, $\mathrm{II}_1$,
$\mathrm{II}_{\infty}$, but we do not yet know whether
$\mathrm{III}_{\infty}$ really exists.''}%
\endnote{Von Neumann, letter to Marshall  Stone, March 1935.}

\end{quotation}

\begin{quotation}

\noindent
{\itshape
``My dear Mr. Halperin, This is to tell you that I have established
the existence of factors of class $\mathrm{III}_{\infty}$ at last.......

I have now even some hopes and ideas about the isomorphism-situation
in factors of class $\mathrm{II}_1$. I think, that I am making headway
here too but this may just be a fit of optimism, due to the euphoria
about killing of $\mathrm{III}_{\infty}$!''}%
\endnote{Von Neumann, letter to Israel Halperin, June 1939.}

\end{quotation}

\section{Continuous geometries}

\begin{quote} {\it ``Continuous geometry was invented by von Neumann in the fall of 1935. His previous work on rings of operators in Hilbert space, partly in collaboration with F.~J.~Murray, had led to the discovery of a new mathematical structure which possessed a dimension function (cf. F.~J.~Murray and J.~von Neumann, \emph{On Rings of Operators}, Annals of Mathematics, vol.~37 (1936), page 172, Case   ($\mathrm{II}_1$)). The new structure had incidence properties resembling those of the system $L_n$ ($L_n$ denotes the lattice of all linear subsets of an $n - 1$ dimensional projective geometry), but its dimension function assumed as values all real numbers in the interval $(0, 1)$."}\footnote{Israel Halperin, Foreword to {\it Continuous Geometry}, by John von Neumann, Princeton University Press.} 
\end{quote}

The foundations of quantum mechanics can be approached from two very different perspectives: one that begins with a Hilbert space structure as the basic framework,  and another, more fundamentalist approach, that attempts to derive the Hilbert space from deeper, abstract principles, notably the lattice of propositions or measurements. This latter approach, pioneered by John von Neumann, draws on a compelling analogy to the introduction of coordinates in projective geometry and utilizes his concept of {\it continuous geometry}. Von Neumann's approach bridges the logical foundations of quantum mechanics, deeply rooted in experiments like Stern-Gerlach,  with the 
Hilbert space formalism, which is a direct offspring of Schr\"{o}dinger's approach to quantum mechanics.  From the lattice of quantum measurements, the Hilbert space should emerge naturally. This perspective parallels the introduction of coordinates in projective geometry, where an abstract structure gains concrete realization as the lattice of subspaces of a vector space. 

\medskip

In classical \emph{projective geometry}, as we already saw in Section \ref{Projective}, geometric objects such as points, lines, and planes are organized according to their dimensionality. For example, in a projective plane, points are considered 0-dimensional, lines are 1-dimensional, and the entire plane is 2-dimensional. The dimension of these geometric objects is always a non-negative integer.
Von Neumann's insight was to develop a theory where dimensions could take  \emph{continuous} values, not just integers. This was motivated by his earlier work on  operator algebras, particularly von Neumann algebras.  As we saw,   von Neumann realized that 
the dimensionality associated with   projections in a  von Neumann algebra  could take non-integer values. This led him to define a new type of geometry called \emph{continuous geometry},  which would extend the classical notion of dimension.

\medskip 

At the heart of continuous geometry is the notion of a \emph{lattice}\endnote{A \text{\it lattice} is a partially ordered set (poset) in which every pair of elements \( a \) and \( b \) has both:
\begin{itemize}
    \item A \text{\it least upper bound} (supremum), called their {\it join} and denoted \( a \vee b \),
    \item A \text{\it greatest lower bound} (infimum), called their  {\it meet} and denoted \( a \wedge b \).
\end{itemize}
Two important classes of lattices are   the lattice of subsets of a set and the lattice of subspaces of a vector space. They  share a common lattice structure but exhibit significant differences due to their underlying nature. The lattice of subsets of a set \( S \) is a Boolean lattice, where the operations of union (\( \cup \)) and intersection (\( \cap \)) define the join and meet, respectively; union and intersection distribute over each other, and the complement of a subset is unique. Every element (subset) has a well-defined complement, satisfying the classical Boolean properties. In contrast, the lattice of subspaces of a vector space \( V \), ordered by inclusion, is a modular lattice rather than a Boolean one. The operations of join (\( U + W \)) and meet (\( U \cap W \)) correspond to the sum and intersection of subspaces, and every subspace has a complement within the lattice, but this complement is not unique. This difference arises because subspaces inherently depend on linear structure, making the lattice modular rather than distributive. Additionally, while the cardinality of subsets characterizes their size in the Boolean lattice, the dimension of subspaces, as defined in linear algebra, serves as the analogue in the subspace lattice. These distinctions reflect the richer algebraic structure of vector spaces compared to simple sets.}. In classical projective geometry, geometric objects can be organized into a \emph{lattice} where elements represent subspaces (e.g., points, lines, planes), and the operations of the lattice correspond to intersection and span.
In von Neumann's continuous geometry, we again work with lattices, 
but the dimension function, \( \dim \), which will emerge, is no longer integer-valued.   Instead, \( \dim \) can take values in the real interval \( [0, 1] \), allowing for a continuous range of dimensions. Let us give a formal definition.

\medskip 
A \emph{continuous geometry} is defined as a complete, modular lattice \( L \) with the continuity property:
 $$ \Big (\bigwedge _{\alpha \in A}a_{\alpha }{\Big )}\lor b=\bigwedge _{\alpha }(a_{\alpha }\lor b), $$ 
where $A$ is a totally ordered set and if   $\alpha < \beta $ then $a_{ \alpha } < a_{ \beta} $, and the same  holds with $\wedge$ and $\lor $  reversed.
In addition, every element in $L $ is assumed to have a  complement, and $L$ is irreducible in a suitable sense.  

\medskip 

Using these axioms, von Neumann showed there is a (unique)  dimension function \( \dim \colon L \to [0, 1] \) satisfying the following properties:
\begin{itemize}
        \item \( \dim(a) = 0 \) if and only if \( a = 0 \) (the zero element of the lattice).
        \item \( \dim(a) = 1 \) if and only if \( a = 1 \) (the unit element of the lattice).
\item  If $a<b $ then  $\dim(a) <  \dim(b)$.
        \item \( \dim(a) + \dim(b) = \dim(a \vee b) + \dim(a \wedge b) \), where \( a \vee b \) and \( a \wedge b \) are the join and meet operations in the lattice. 
\end{itemize}
This last property, called {\it modularity},  ensures that the dimension function behaves in a way that reflects the geometric intuition of measuring the ``size"  or ``dimension" of a subspace, even when dimensions are allowed to vary continuously. For the lattice of subspaces of an $n$-dimensional projective geometry, $\dim$ normalizes the projective dimension plus one: a $k$-dimensional subspace has $\dim=(k+1)/(n+1)$.
    
\medskip 

Von Neumann’s earlier work on  operator theory heavily influenced the development of continuous geometry. In a von Neumann algebra, projection operators correspond to closed subspaces of a Hilbert space, and these projections  form a lattice under inclusion. 
One of the most significant examples of continuous geometry arises from the II\(_1\)  factors.  In a type II\(_1\) factor, the trace of projections does  not give  integer dimensions but instead can take any real value in \( [0, 1] \). This is a natural  example of continuous geometry. 
To summarize,  von Neumann's continuous geometry extends the classical geometry of subspaces to the realm of infinite-dimensional spaces, where projections can behave in more interesting ways. The  introduction of continuous dimensions by von Neumann was an important precursor  for understanding spaces where the classical notions of dimension and geometry break down. As we shall explain in Section \ref{factgeom}, the continuous dimensions play a key role in the geometry of covering spaces and foliations.

\section{The classification and structure theory of type III factors}\label{typethree}

\medskip

The state of affairs, which left out type III factors as those that were neither type I nor type II, changed completely in Alain Connes's thesis in 1972\endnote{Alain Connes, Une classification des facteurs de type III. (French) Ann. Sci. École Norm. Sup. (4) 6 (1973), 133-252. } when he  showed how to classify and reduce type III factors to the crossed products of type II by automorphisms. He  found himself, through a considerable intervention of ``serendipity," at the crossroads of two theories: the theory of H.~Araki and J.~Woods of infinite tensor products of type I factors, and that of Minoru Tomita, a brilliant and highly original  Japanese mathematician whose ideas were brought to light and enhanced by Masamichi 
Takesaki, whose lectures he (Connes) had attended in Seattle in the summer of 1971.

Dixmier's introduction of \emph{quasi-Hilbert algebras} in the 1950s may be seen, in retrospect, as an early precursor of Tomita's modular theory.  In a quasi-Hilbert algebra, a $*$-algebra is endowed with an inner product such that left and right multiplications act as commuting families of bounded operators on its Hilbert completion.  This setting already contains, in latent form, the duality between an algebra and its commutant that later became central in Tomita's work.  The anti-linear map $a \mapsto a^{*}$, densely defined on the algebra, together with Dixmier's second (modular) map, plays the role of the Tomita operator, whose polar decomposition yields the modular conjugation and modular operator.  In this sense, Dixmier's construction encapsulated---before Tomita---the algebraic skeleton of modular theory: an interplay between left and right actions, an intrinsic involution, and a faithful weight inducing both the Hilbert structure and the modular dynamics that Tomita and Takesaki would later make explicit.

\medskip 

Besides giving a rigorous exposition of Tomita's work\footnote{The manuscript of Tomita was notoriously difficult to understand, but, according to Takesaki, when Tomita was invited to lecture, he was always able to explain the delicate points of his proof.}, Takesaki made a key contribution by showing that the one-parameter group of automorphisms implemented by the modular operator is uniquely characterized by its relation with the vector state $\varphi$ through the KMS condition. 
A previous decisive step  had been  taken by Rudolf Haag, Nico Hugenholtz, and Marinus Winnink in their 1967 formulation of the \emph{Kubo-Martin-Schwinger} (KMS) condition.  Their work provided a mathematically rigorous characterization of equilibrium states for infinite quantum systems in the operator-algebraic setting.  The KMS condition replaced the Gibbs ensemble, which loses meaning in the thermodynamic limit, by an intrinsic criterion involving the analyticity and periodicity properties of correlation functions with respect to the time evolution.  This formulation not only gave equilibrium a precise algebraic meaning but also gave the key tool for the deep connection between thermal states and the modular automorphism group. In this sense, the Haag-Hugenholtz-Winnink paper stands as a cornerstone in the synthesis of operator algebra theory and quantum statistical mechanics.

\begin{figure}[H]
\begin{center}
\includegraphics[scale=0.4]{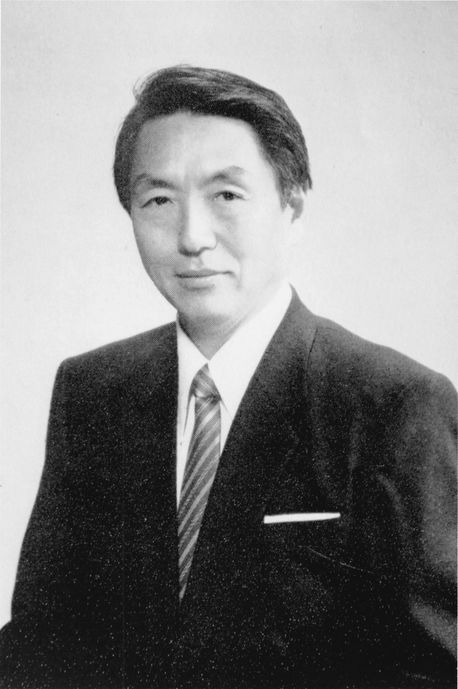}
\end{center}
\caption{Minoru Tomita \label{tomita} }
\end{figure}

  The Tomita-Takesaki theory\endnote{Tomita-Takesaki theory is  fundamental in  the study of von Neumann algebras and plays a crucial role in the analysis of the modular structure of operator algebras. Introduced by Minoru Tomita and later expanded by Masamichi Takesaki, the theory provides powerful tools for understanding the internal symmetries of von Neumann algebras, particularly in relation to automorphisms and the modular operator associated with a given state or weight.

The main result of Tomita-Takesaki theory establishes that for any von Neumann algebra \( \mathcal{M} \) acting on a Hilbert space \( \mathcal{H} \) and equipped with a faithful normal state \( \varphi \), the modular operator \( \Delta_\varphi \) and the modular conjugation \( J_\varphi \) give rise to a one-parameter group of automorphisms, known as the modular automorphism group. This theory has deep applications in quantum statistical mechanics, the theory of operator algebras, and quantum field theory.

Let \( \mathcal{M} \) be a von Neumann algebra acting on a Hilbert space \( \mathcal{H} \), and let \( \varphi \) be a faithful normal state on \( \mathcal{M} \). Through the  GNS (Gelfand-Naimark-Segal)  construction, the state \( \varphi \) defines, in the Hilbert space of the GNS construction, a cyclic and separating vector \( \Omega \) such that:
\[
\varphi(A) = \langle A \Omega, \Omega \rangle \quad \text{for all } A \in \mathcal{M}.
\]
The modular operator \( \Delta_\varphi \) and the modular conjugation \( J_\varphi \) are defined as part of the polar decomposition of the anti-linear operator \( S \) given by the closure of the operator:
\[
S A \Omega = A^* \Omega \quad \text{for all } A \in \mathcal{M}.
\]
The  polar decomposition of  \( S \)  is:
\[
S = J_\varphi \Delta_\varphi^{1/2},
\]
where \( J_\varphi \) is an anti-unitary operator and \( \Delta_\varphi \) is a positive selfadjoint operator, known as the modular operator.
The Tomita-Takesaki theory tells us that the modular operator \( \Delta_\varphi \) generates a one-parameter family of automorphisms of \( \mathcal{M} \) through the following relation:
\[
\sigma_t^\varphi(A) = \Delta_\varphi^{it} A \Delta_\varphi^{-it} \quad \text{for all } t \in \mathbb{R}, A \in \mathcal{M}.
\]
This family of automorphisms \( \{ \sigma_t^\varphi \}_{t \in \mathbb{R}} \) is called the  modular automorphism group associated with the state \( \varphi \). With this notation, which is that of Takesaki, it is the group \( \sigma_{-t}^\varphi \) which satisfies the KMS condition at \( \beta=1 \) in the form stated in the text. The modular conjugation \( J_\varphi \) satisfies the property:
\[
J_\varphi \mathcal{M} J_\varphi = \mathcal{M}'.
\]
This means that the modular conjugation \( J_\varphi \) maps the algebra \( \mathcal{M} \) to its commutant \( \mathcal{M}' \), providing a deep connection between the algebra and its commutant.} gives, in the general case of von Neumann algebras, the existence and uniqueness of an automorphism group which satisfies the KMS condition.\endnote{ 
In quantum statistical mechanics, the Kubo-Martin-Schwinger (KMS) condition is a mathematical characterization of equilibrium states in thermal quantum systems. It provides a rigorous way of describing thermal equilibrium for states in the algebraic approach to quantum statistical mechanics, using the framework of operator algebras (e.g., \( C^* \)-algebras and von Neumann algebras).
Let \( \mathcal{A} \) be a \( C^* \)-algebra of observables for a quantum system, and let \( \varphi \) be a state on \( \mathcal{A} \). The dynamics of the system is described by a one-parameter group of automorphisms \( \{ \alpha_t \}_{t \in \mathbb{R}} \) of \( \mathcal{A} \), where \( \alpha_t(A) \) represents the time evolution of the observable \( A \in \mathcal{A} \) at time \( t \). The KMS condition provides a criterion for thermal equilibrium of the state \( \varphi \) with respect to this dynamics at inverse temperature \( \beta \).
The state \( \varphi \) satisfies the  KMS condition  at inverse temperature \( \beta \) if, for all pairs of observables \( A, B \in \mathcal{A} \), there exists a function \( F_{A, B}(z) \), analytic in the strip \( 0 < \text{Im}(z) < \beta \) and continuous and bounded on the closed strip \( 0 \leq \text{Im}(z) \leq \beta \), such that:
\[
F_{A, B}(t) = \varphi(A \alpha_t(B)) \quad \text{and} \quad F_{A, B}(t + i\beta) = \varphi(\alpha_t(B) A) \quad \text{for all} \quad t \in \mathbb{R}.
\]
For finite systems, the Gibbs state \( \varphi_\beta(A) = \frac{\text{Tr}(e^{-\beta H} A)}{\text{Tr}(e^{-\beta H})} \)  gives  an  example of a  KMS state  at inverse temperature \( \beta \) for the time evolution \( \alpha_t(A) = e^{itH} A e^{-itH} \). It satisfies the KMS condition and is a standard equilibrium state in quantum statistical mechanics.
The KMS  condition  generalizes the classical Gibbs condition for thermal equilibrium and is crucial for studying quantum statistical systems in equilibrium. 
It implies a specific relationship between time evolution and the cyclic properties of thermal states, capturing the essence of thermal equilibrium in both finite and infinite quantum systems.}

 \medskip

{\bf Theorem (Tomita-Takesaki).}
{\it Let $\mathcal{M}$  be a von Neumann algebra and $\varphi$ a faithful normal state on $\mathcal{M}$.  Then there exists  a 
unique
one-parameter group
$$
t\mapsto
\sigma_t^\varphi \in  \Aut(\mathcal{M})
$$
such that $\varphi$ fulfills the  KMS condition for $\beta=1$ with respect to $\sigma_{-t}^\varphi$.}

\medskip

On his return  to Paris,  Connes attended the opening of Jacques Dixmier's seminar on operator algebras. Dixmier was asking for volunteers to present the papers he had selected for his seminar. Connes  raised his  finger a little at random and received a paper on the theory of Huzihiro Araki and Jim Woods of infinite tensor products of factors.\endnote{Let \( \{M_i\}_{i \in I} \) be a family of von Neumann algebras, each acting on a Hilbert space \( H_i \), and let \( \{\xi_i\}_{i \in I} \) be a family of unit vectors \( \xi_i \in H_i \) (called the \emph{reference vectors}).
The \emph{infinite tensor product} of the \( M_i \) with respect to the \( \xi_i \) is the von Neumann algebra
\[
\bigotimes_{i \in I} (M_i, \xi_i)
\]
acting on the \emph{infinite tensor product Hilbert space}
\[
\bigotimes_{i \in I} (H_i, \xi_i),
\]
where the Hilbert space is defined as the completion of the linear span of the tensors \( \bigotimes_{i} x_i \), with \( x_i \in H_i \) and \( x_i=\xi_i \) for all but finitely many \( i \), for the inner product \( \langle \bigotimes_i x_i, \bigotimes_i y_i \rangle=\prod_i \langle x_i, y_i \rangle \), in which only finitely many factors differ from 1.
The algebra \( \bigotimes_{i \in I} (M_i, \xi_i) \) is the von Neumann algebra generated by the operators that act as elements of \( M_i \) on the \( i \)-th factor and as the identity elsewhere.

Infinite tensor products of von Neumann algebras frequently give rise to \emph{type III factors}. This occurs because the infinite tensor product often has no trace or a trace that is not normal. The \emph{lack of a normal trace} is one of the defining characteristics of type III factors.
Consider a sequence of von Neumann algebras \( \mathcal{M}_n \), each isomorphic to a \emph{type I factor}, but equipped with a non-tracial state \( \varphi_n \). For example, consider \( \mathcal{M}_n = B(\mathcal{H}_n) \), where \( \mathcal{H}_n \) is a two-dimensional Hilbert space (so each \( \mathcal{M}_n \) is of type I\(_2\)).
Define a non-tracial state \( \varphi_n \) on each \( \mathcal{M}_n \), such as a \emph{thermal state} at inverse temperature \( \beta \):
\[
\varphi_n(A) = \frac{\text{Tr}(e^{-\beta h_n} A)}{\text{Tr}(e^{-\beta h_n})},
\]
where \( h_n \) is a  Hamiltonian for the \( n \)-th system. Since \( \varphi_n \) is not a vector state on \( \mathcal{H}_n \) (its density matrix has rank 2), one lets \( \mathcal{M}_n \) act on the first factor of the Hilbert space of the GNS construction of \( \varphi_n \), \( \mathcal{H}_n\otimes\mathcal{H}_n=\mathbb{C}^2\otimes\mathbb{C}^2 \), where \( \varphi_n \) is the vector state of a unit vector \( \xi_n \), taken as reference vector.
The infinite tensor product of these algebras \( \bigotimes_{n=1}^\infty (\mathcal{M}_n, \xi_n) \) will typically yield a \emph{type III von Neumann algebra}, because the reference states \( \varphi_n \) lead to an absence of a normal trace on the infinite product. The type III nature of these factors reflects the infinite number of degrees of freedom in the system and the failure of finite-dimensional concepts like trace, minimal projections or density matrices.

Type III von Neumann factors naturally arise in \emph{quantum field theory} (QFT) due to the infinite number of degrees of freedom in field theories. For example, the algebra of observables localized in a bounded region of spacetime in a QFT is often a type III von Neumann algebra. The infinite tensor product construction helps describe how the local quantum observables are organized over spacetime.
In quantum field theory, the algebras of local observables are typically type III factors, which have no trace, and the vacuum state, cyclic and separating for them, gives them a highly non-trivial modular structure. The \emph{Tomita-Takesaki modular theory}  plays a crucial role in understanding the dynamics of these algebras and their entanglement properties, especially in relation to the entanglement entropy.} To his  surprise, when Connes read the article, he  realized (on the train coming back from the seminar) that there was a link with Tomita-Takesaki theory. He  immediately wrote to Dixmier and this is how his  thesis work started with the two Comptes Rendus notes\endnote{Alain Connes, Un nouvel invariant pour les algèbres de von Neumann. (French) C. R. Acad. Sci. Paris S\' er. A-B 273 (1971), A900-A903, and Calcul des deux invariants d'Araki et Woods par la th\' eorie de Tomita et Takesaki. (French) C. R. Acad. Sci. Paris S\' er. A-B 274 (1972), A175-A177.}. This was just a starting point and the major difficulty was to understand how the time evolution $\sigma_t^\varphi$ associated to a faithful normal state $\varphi$ depends upon the choice of $\varphi$.   The concrete examples of the Araki-Woods factors were providing a mine of explicit computations guiding towards the answer which turned out to be very simple: the time evolution is  independent of the state modulo inner automorphisms! To formulate this precisely we need the notion of the {\it outer automorphism group}. For any $*$-algebra $\mathcal{M}$, the group of inner automorphisms of  $\mathcal{M}$ forms a  normal subgroup of the group of all $*$-automorphisms of $\mathcal{M}$, and the quotient group  is called the group of outer automorphisms of $\mathcal{M}.$ In other words we have an exact sequence of the form 
$$ 1 \to \text{Int}(\mathcal{M}) \to \text{Aut}(\mathcal{M}) \to {\rm Out}(\mathcal{M}) \to 1.  $$
Notice that inner automorphisms are always there for noncommutative algebras and are thus not so revealing, unlike the quotient group ${\rm Out}(\mathcal{M})$! The key result then found by Connes in April 1972, and published in 
``Groupe modulaire d'une algèbre de von Neumann," C. R. Acad. Sci. Paris Sér. A-B 274 (1972), A1923-A1926, is the following: 

\medskip 

 {\bf Theorem.} {\it The class of $\sigma_t^\varphi$ in ${\rm Out}(\mathcal{M})$ does not depend on $\varphi$.}

\medskip 

Thus a  von Neumann algebra $\mathcal{M}$  has a canonical time evolution\footnote{Since $\delta$ is canonical, $\delta(\R)$ is contained in the center of ${\rm Out}(\mathcal{M}).$}
$$
\mathbb{R} \stackrel{\delta}{\longrightarrow} {\rm Out}(\mathcal{M}).
$$

Let us  explain the genesis of this result, which came from computations of explicit examples provided by the Araki-Woods theory of infinite tensor products of type I factors. 
These factors are  intimately related to quantum mechanical systems that have an infinite number of degrees of freedom. The simplest example is to start with the finite system, given by a state $\varphi$  on the algebra of $2 \times  2$  matrices, and repeat it  an infinite number of times. Mathematically this means that on the involutive algebra which is the union of the inductive system $
\otimes_1^N M_2(\C)
$ of matrix algebras, for the embeddings $x\mapsto x\otimes 1$,
 you use the state given by the infinite tensor product $\varphi^{\otimes \infty} =\otimes_1^\infty \varphi$  of the state $\varphi$ to obtain a Hilbert space $\cH$ and  a factor $\mathcal{M}$ in $\cH$. This factor depends on the choice of the original state $\varphi$;  if this state is faithful but not a trace, you get a type III factor $\mathcal{M}$.
And the intuitive idea (which comes after doing computations of concrete examples) is that when dealing with another faithful normal state $\psi$ on the obtained factor,   the new temporal evolution $\sigma_t^\psi$ will not really be different from the one obtained using $\varphi^{\otimes \infty}$.  It only differs by a perturbation which is very local, namely by inner automorphisms. \newline
The theory immediately leads to the group of periods  $T(\mathcal{M})\subset \R$ which is a subgroup of the real numbers defined by 
$$
t\in T(\mathcal{M})\iff \sigma_t^\psi \in  \text{Int}(\mathcal{M})
$$
and the theorem shows that this condition is independent of the choice of the faithful normal state $\psi$, which makes it readily computable.
Moreover  the  subgroups $T(\mathcal{M})$ are not necessarily closed in $\R$, which gives very many examples.

\medskip 

Let us quote the review by Takesaki, in Mathematical Reviews, of Connes's Comptes Rendus note of April 1972:
\begin{quote}
{\it ``Given two faithful normal states $\varphi$ and $\psi$ on a von Neumann algebra $M$, the author shows that there exists a strongly continuous one-parameter family $\left\{u_t\right\}$ of unitaries in $M$ such that $\sigma_t{ }^\psi(x)=u_t \sigma_t{ }^{\varphi}(x) u_t{ }^*, x \in M$ and $t \in \mathbf{R}$, and $u_{s+t}=u_s \sigma_s{ }^{\varphi}\left(u_t\right), s, t \in \mathbf{R}$, where $\left\{\sigma_t{ }^{\varphi}\right\}$ and $\left\{\sigma_t{ }^\psi\right\}$ denote, of course, the modular automorphism groups of $M$ associated with $\varphi$ and $\psi$, respectively. With this result, the reviewer believes that the theory of purely infinite von Neumann algebras has reached a completely new stage. Actually, the author further announces, in the next paper reviewed below [MR0303306], that the factors of type III are classified into those of type $\mathrm{III}_\lambda, 0 \leq \lambda \leq 1$, according to his algebraic invariant $S(M)$ given in a previous note [C. R. Acad. Sci. Paris Sér. A-B 273 (1971), A900-A903; MR0290119], as well as a structure theorem of factors of type $\mathrm{III}_\lambda, 0<\lambda<1.$"}
\end{quote}

The second invariant  $S(\mathcal{M})$ of the factors, defined by taking the intersection of the spectra of the modular operators, became computable thanks to the above result of uniqueness of the temporal evolution, and $S(\mathcal{M})\cap\R_+^*$ was shown to be a closed subgroup of the multiplicative group of positive real numbers. This gave the classification of type III factors into subtypes III$_\lambda$, where $\lambda\in [0,1]$  labels the closed  subgroup  $S(\mathcal{M})\cap\R_+^*$: 
$$
0<\lambda<1\implies  S(\mathcal{M})=\{0\}\cup \lambda^\Z, \ \ \lambda=1 \implies S(\mathcal{M})=[0,\infty), \ \ \lambda=0\implies S(\mathcal{M})=\{0,1\}.
$$ 
 The fundamental invariant of factors is the {\em modular spectrum}  $S(\mathcal{M})$ of Connes. It gave him the subdivision of type III into 
 type  III$_\lambda$, defined for $0<\lambda<1$ by the condition   $S(\mathcal{M})\cap \R_+^*=\lambda^{\Z}$.  The reduction of type III to type II and automorphisms  was discovered in June 1972 and announced in a subsequent Comptes Rendus note.  He  showed   that the classification of factors of type  III$_\lambda$, $\lambda\in [0,1)$,  is reduced to that of type II rings of operators and their automorphisms thanks to a crossed product decomposition: $$
\mathcal{M}=\mathcal{N}\rtimes_\theta \Z, \ \ \mathcal{N} \ \text{type} \ {\rm II}_\infty, \ \theta \in \Aut(\mathcal{N}).
$$
In the case III$_\lambda$, $\lambda\in (0,1)$, $\mathcal{N}$ is a factor and the automorphism $\theta \in \Aut(\mathcal{N})$ is of module $\lambda$, \ie it scales the trace by the factor $\lambda$.
In the III$_0$ case, $\mathcal{N}$ has a non-trivial center and, using the restriction of $\theta$ to the center, one obtains a very rich invariant of measure-theoretic nature\footnote{This invariant was later identified as the flow of weights in the joint paper  Connes, Alain; Takesaki, Masamichi. The flow of weights on factors of type III. Tohoku Math. J. (2) 29 (1977), no. 4, 473-575.}
 which Connes used in July 1972  to show the existence of hyperfinite factors (\ie factors which are obtained as weak closures of colimits of finite-dimensional algebras) which are not isomorphic to any  ITPFI\footnote{Infinite tensor product of finite type I factors.} factor. His proof used a deep result of ergodic theory due to Wolfgang Krieger\footnote{Krieger, Wolfgang.
On the infinite product construction of non-singular transformations of a measure space.
Invent. Math. 15 (1972), 144-163.}.  \newline
For the general structure theory only the case III$_1$ remained open and  was solved later by Takesaki, who showed that factors of type III$_1$ were also obtained from type II factors  using crossed products by $\R_+^*$.

\medskip 
  \begin{figure}[H]
\begin{center}
\includegraphics[scale=0.6]{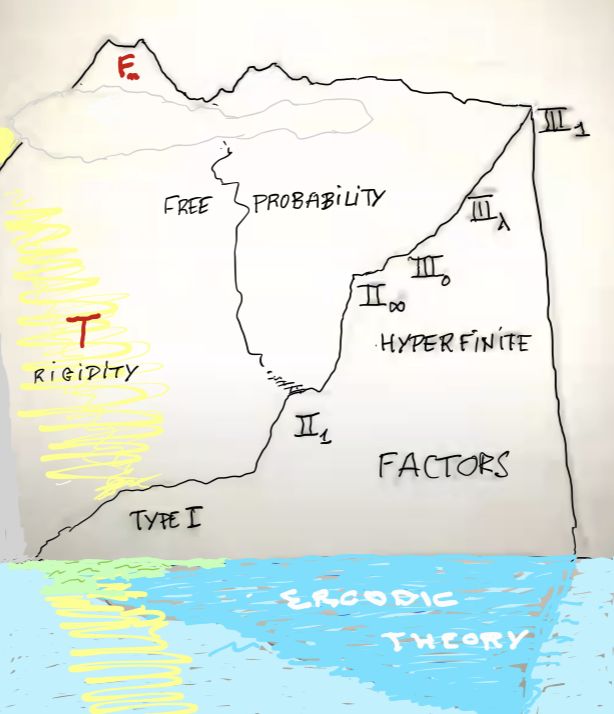}
\end{center}
\caption{A landscape of the theory of factors. Will the  guardian angel of the peak grant us passage?  Or shall we forever wander in the shadow of the unknown, longing for a glimpse beyond the veil?  }\label{2001}
\end{figure}

The next step was to use this classification 
 in the case of hyperfinite factors. One key difficulty was that even the classification of hyperfinite  factors of type II$_\infty$ was unknown.  A task which Connes  devoted  himself  to in the following years and completed in the paper   ``Classification of injective factors. Cases II$_1$, II$_{\infty}$, III$_\lambda$, $\lambda \neq 1$," Ann. of Math. (2) 104 (1976), no. 1, 73-115.  Again the case $\lambda=1$ proved to be the most recalcitrant and was the only one left open after his  1975 results. It was finally solved by the Danish mathematician Uffe  Haagerup in the 1980s. We refer to Chapter 5 of the 1994 book {\it Noncommutative Geometry} for a detailed description of these results.

\section{A  picture of the theory of factors}
We shall now describe in some detail  a mental picture of the theory of factors sketched in   Figure \ref{2001}. As we just explained, the theory of hyperfinite factors found a complete classification thanks to the reduction of type III factors to type II and automorphisms and also another key ingredient: the notion of injective factors (a factor $M\subset B(\mathcal{H})$ is injective when it is the range of a conditional expectation of norm one from $B(\mathcal{H})$, and Connes showed in 1976 that, for factors with separable predual, being injective is equivalent to being hyperfinite). In order to understand this latter notion, it is quite important to develop an analogy between factors of type II$_1$ and discrete groups. This analogy is based on the notion of correspondence, a familiar notion of algebraic geometry, which we already met in Chapter \ref{GeomSpec}. Thus, in the case of II$_1$ factors, a correspondence is simply a bimodule over the II$_1$ factor, namely a Hilbert space, which is endowed with two commuting actions, one on the left, one on the right, of the II$_1$ factor in the Hilbert space. There is a dictionary that translates from classical notions of discrete group representations to correspondences on factors of type II$_1$. The simplest examples of such correspondences are given by the analogue of the trivial representation, which is the bimodule called the standard form of the II$_1$ factor. In general let $M$ be a von Neumann algebra. The identity correspondence between $M$ and $M$ is the canonical bimodule $L^2(M)$ of $\frac{1}{2}$-densities on $M$. When $M$ is a II$_1$ factor, this bimodule is simply the Hilbert space obtained by completing $M$ with respect to the inner product associated to the unique normalized trace on $M$. The coarse correspondence for a II$_1$ factor $M$ is obtained using the Hilbert space $L^2(M)\otimes L^2(M)$ on which $M$ acts on the left by $x(\xi\otimes \eta)=x\xi\otimes \eta$ and on the right by $(\xi\otimes \eta)y=\xi\otimes (\eta y)$.   In the analogy with discrete groups and representations, one has the following dictionary: 
\begin{table}[H]
\begin{center}
\caption{Here are a few entries in the analogy:}
\bigskip
\label{tab:1}       % Give a unique label
\begin{tabular}{| c | c |}%{m{5cm}m{5cm}}
\hline
&\\
Discrete group $\Gamma$ & Factor $M$ \\ &\\
\hline &\\
Unitary representation & Bimodule  \\
&\\ \hline&\\
Trivial representation & Identity correspondence  \\
&\\ \hline &\\
Regular representation  & Coarse correspondence  \\
&\\
\hline &\\
Amenable group & Hyperfinite factor \\ 
&\\
\hline &\\
Property T & Property T\\ &\\
\hline &\\
Tensor product  & Composition of correspondences\\ &\\
\hline 
\end{tabular}
\end{center}
\end{table}

Here are two key results which show the strength of the analogy. Recall that a discrete group $\Gamma$ is amenable if and only if  the trivial representation is weakly contained in the regular representation. The analogue for factors of type II$_1$ is:

\medskip 

{\bf{Theorem.}} {\it Let $N$ be a factor of type $\mathrm{II}_1$. Then the identity correspondence is weakly contained in the coarse one if and only if $N$ is hyperfinite.}

\medskip

Moreover for discrete groups, property T of Kazhdan is a key example of a rigidity result which falls  in the large class of {\it rigidity theorems}. The general theme is to   describe mathematical structures that are uniquely determined by limited initial data. These results arise in geometry, group theory, and operator algebras, revealing deep inflexibility in certain mathematical settings. A classical example is  {\it Mostow rigidity}, which shows that topology uniquely determines geometry in higher-dimensional hyperbolic manifolds. Here is its  exact formulation: 

\medskip 

{\bf{Theorem} (Mostow rigidity).}
 {\it Let $M$ and $N$ be complete, finite-volume hyperbolic manifolds of dimension $n \ge 3$. 
If there exists an isomorphism 
\[
f\colon \pi_1(M) \longrightarrow \pi_1(N),
\]
then there exists a unique isometry $F\colon M \to N$ inducing $f$ on fundamental groups. }

\medskip

In particular, the complete hyperbolic metric on a finite-volume manifold of dimension $n \ge 3$ is uniquely determined up to isometry by its fundamental group.

\medskip

Coming back to factors of type II$_1$, rigidity played a key role in solving one of the problems left open by Murray and von Neumann. In {\it On rings of operators IV} (1943), they had defined the {\it{fundamental group}} of a factor $M$ of type II$_1$ as the set of $t>0$ for which the amplification $M^t$ of $M$ by $t$ (for $t\le 1$, the reduced factor $pMp$ with $p$ a projection of trace $t$) is isomorphic to $M$, or equivalently as the range of the module 
$$
{\rm Mod}:\Aut(M\otimes I_\infty)\to \R_+^*.
$$ 
We already saw the role of the module as an invariant of automorphisms of factors of type II$_\infty$. It is defined as the positive scalar by which the automorphism $\theta$  rescales the trace $\tau$ which,  being infinite,  is defined up to multiplication by a positive scalar. Thus  one has 
$$
{\rm Mod}(\theta)=\lambda\iff \tau\circ \theta=\lambda\, \tau.
$$
Up to 1980 there was no example of a factor of type II$_1$ whose fundamental group was different from $\R_+^*$. In 1980, Connes\footnote{Connes, A. A factor of type $\mathrm{II}_1$ with countable fundamental group. J. Operator Theory 4 (1980), no. 1, 151-153.} used discrete groups with property T to construct an example of a factor  of type $\mathrm{II}_1$ with countable fundamental group. This used the factor $L(\Gamma)$ associated to the left regular representation of the discrete group $\Gamma$.
Moreover Connes and  Vaughan Jones\footnote{ Connes, A.; Jones, V. Property T for von Neumann algebras. Bull. London Math.
Soc. 17 (1985), no. 1, 57-62.}  showed that:

\medskip 

{\bf{Theorem}.}   {\it Let $\Gamma$ be a discrete group with infinite conjugacy classes. Then $\Gamma$ has property $T$ if and only if the identity correspondence of the $\mathrm{II}_1$ factor $L(\Gamma)$ is isolated.}

Von Neumann algebras provide an analytic framework to study discrete groups via operator algebras. Given a countable discrete group \( \Gamma \), its  {\it group von Neumann algebra} \( L(\Gamma) \) encodes key measure-theoretic properties of \( \Gamma \). A fundamental rigidity question is:
\begin{center}
    \textit{To what extent does \( L(\Gamma) \) retain information about \( \Gamma \)?}
\end{center}

 In 1980, Connes formulated a fundamental rigidity problem stating that if $\Gamma$ is an ICC (infinite conjugacy class) property T group, then its group von Neumann algebra $L(\Gamma)$ completely remembers the group up to isomorphism.\endnote{A. Connes, \textit{Classification des facteurs}. Operator algebras and applications, Part 2 (Kingston, Ont., 1980), Proc. Sympos. Pure Math., vol. 38, pp. 43-109, Amer. Math. Soc., Providence, R.I., 1982. } This problem (referred to as a conjecture) suggested that such von Neumann algebras exhibit strong rigidity, preventing different groups from having the same von Neumann algebra.
Using deformation/rigidity techniques, in the last two decades Sorin Popa established profound rigidity results that parallel Mostow's theorem. For example he showed that 
 for certain  ICC  groups, their von Neumann algebras determine the group up to isomorphism:
\[
L(\Gamma_1) \cong L(\Gamma_2) \quad \Rightarrow \quad \Gamma_1 \cong \Gamma_2.
\]
This is analogous to Mostow rigidity in the sense that the operator-algebraic structure uniquely determines the original discrete group.

\medskip 

Let us quote directly from the book {\it Noncommutative Geometry}\footnote{Alain Connes, {\it Noncommutative  Geometry}, 1994.}, where the question is formulated as follows:
\begin{quote}
{\it The factors with property $T$ enjoy remarkable rigidity properties.
For example, there does not exist a nontrivial sequence
$N_n\subset N_{n+1}$ of subfactors with $\bigcup N_n$ dense in $N$.
The main problem is as follows:}

\medskip

\noindent
{\it {\bf Problem 1.}}
{\it Show that if $\Gamma_1$ and $\Gamma_2$ are not isomorphic, then
$R(\Gamma_1)$ and $R(\Gamma_2)$ [$R(\Gamma)=L(\Gamma)$] are not isomorphic.}

\medskip

{\it Of course, here $\Gamma_1$ and $\Gamma_2$ are rigid in the sense
defined above [that is, with property T] (for amenable groups, the situation is radically
opposite; see Section 9 [of Chapter V of that book]).  The only results known are:
1) if $\Gamma_1$ is rigid, in the above sense, and if $\Gamma_2$ is
discrete in $SL(2,\mathbb{R})$, then there does not exist any
homomorphism of $R(\Gamma_1)$ into $R(\Gamma_2)$;
2) one can distinguish countably many discrete subgroups $\Gamma$ of
$Sp(n,\mathbb{R})$ [$Sp(n,1)$] by their associated factors $R(\Gamma)$.\footnote{M. Cowling and U. Haagerup. {\it Completely bounded multipliers of the Fourier algebra of a simple
Lie group of real rank one.} Invent. Math. 96 (1989), 507-549.      }}

\noindent
{\it {\bf Problem 2.}}
{\it Determine the fundamental group of $R(\Gamma)$ for $\Gamma$
rigid.}
\end{quote}

\medskip

A countable group $G$ is termed \emph{$W^*$-superrigid} if an 
isomorphism of group factors $L(G) \cong L(H)$ forces $G \cong H$ for every 
countable group $H$. The first instances of $W^*$-superrigid groups were 
constructed by Ioana, Popa, and Vaes,\footnote{A. Ioana, S. Popa, and S. Vaes, A class of superrigid group von Neumann algebras, Ann. of Math. (2) 178 (2013), no. 1, 231-286.} and examples 
possessing Kazhdan's property~T were subsequently discovered by Chifan, 
Ioana, Osin, and Sun\footnote{I. Chifan, A. Ioana, D. Osin, and B. Sun, Wreath-like products of groups and their von Neumann algebras I: $W^*$-superrigidity, Ann. of Math. (2) 198 (2023), no. 3, 1261-1303.}. 

\medskip
In August 2026 OpenAI announced in the paper 
``Ten Advances in Mathematics and Theoretical Computer Science"
a counterexample to Problem 1, 
showing that property~T 
alone is not sufficient to recover a discrete group from its von Neumann algebra. But in October 2026, OpenAI announced a full positive solution of
the original rigidity problem for lattices with property T over local fields of characteristic zero
  in the following form.\endnote{OpenAI, \textit{Research Catalog}, item~286, ``Arithmetic rigidity of lattice von Neumann algebras,'' \url{https://github.com/openai/math/blob/main/overview.tex}, with the preprints ``Arithmeticity of twisted finite correspondences for lattices over local fields'' and ``The arithmetic category and stable recovery of lattice factors'' (September 23, 2026), in the same repository. OpenAI notes that the collection contains results at different stages of verification and that some unformalized results may contain errors; see \url{https://github.com/openai/math}.} 

\begin{quote}  Arithmetic rigidity of lattice von Neumann algebras. Classifies finite-index bimodules between scalar-twisted group factors of ICC groups commensurable with property-$(T)$ lattices over characteristic-zero local fields and arbitrary ICC group factors. Every such bimodule is a summand of finite sums of models arising from finite-index subgroup isomorphisms and finite-dimensional projective representations. The classification also recovers the group, scalar cocycle and amplification scale up to the stated stable equivalence.
\end{quote}

\medskip

Another theme is  orbit equivalence and superrigidity. 
Popa  showed that in certain cases, {\it measurable orbit equivalence} implies group isomorphism, meaning that the measure-preserving action fully encodes the algebraic structure.
This accounts for the part of Figure \ref{2001} colored in yellow. The blue lake in this picture is the domain of ergodic theory which provides a faint reflection of the structure of factors and allows one to use many tools which are often quite difficult to transplant to factors. At the time when this picture was explained, during a lecture in Berkeley in 2001, a key discovery had been made  at the level of measure theory by Damien   Gaboriau. The idea of the talk was to provoke the specialists in operator algebras in order that they start transplanting these measure-theoretic notions to the theory of factors.  

\medskip 

Now let us look at the central part of the picture which concerns   {\it free group factors}.
For free groups \( \mathbb{F}_n \) with \( n \geq 2 \), their von Neumann factors \( L(\mathbb{F}_n) \) are  {\it type II\(_1\)} and  {\it non-amenable}. 
It was to address the isomorphism  problem for free group factors that the Romanian-American mathematician Dan  Voiculescu created free probability theory in the 1980s.  Although OpenAI announced in October 2026 that free group factors are all isomorphic,\endnote{OpenAI, \textit{Research Catalog}, item~287, ``All nonabelian free group factors are isomorphic,'' \url{https://github.com/openai/math/blob/main/overview.tex}. OpenAI notes that the collection contains results at different stages of verification and that some unformalized results may contain errors; see \url{https://github.com/openai/math}.} the theory nevertheless is immensely successful in many areas. 
 In this framework, the commutative algebra of {\it random variables} is  replaced by a {\it noncommutative probability space} \( (\mathcal{A}, \varphi) \), where \( \mathcal{A} \) is a unital $*$-algebra (often a von Neumann algebra or a $C^*$-algebra) and \( \varphi: \mathcal{A} \to \mathbb{C} \) is a 
{\it  state} playing the role of expectation. The key concept in free probability is {\it free independence (freeness)}, which serves as a noncommutative analogue of classical independence. A family of unital subalgebras \( \mathcal{A}_1, \mathcal{A}_2, \dots \subset \mathcal{A} \) is called {\it free} if the expectation of a product of centered elements, taken alternately from different subalgebras, always vanishes, i.e.,
\[
\varphi(a_1 a_2 \cdots a_n) = 0 \quad \text{whenever } \varphi(a_i) = 0 \text{ and } a_i \in \mathcal{A}_{j_i} \text{ with } j_1 \neq j_2 \neq \dots \neq j_n.
\]  
This notion replaces classical independence in describing the asymptotics of large random matrices.

\medskip

A groundbreaking result in free probability is {\it Voiculescu’s Asymptotic Freeness Theorem}, which establishes a deep connection between {\it free probability and random matrix theory}. It states that if \( X_N \) is an \( N \times N \) {\it random matrix} of the Gaussian unitary ensemble (GUE), normalized by \( 1/\sqrt{N} \), or of the form \( U_N D_N U_N^* \) with \( U_N \) a Haar-distributed unitary matrix and \( D_N \) a selfadjoint matrix, and if \( Y_N \) is a selfadjoint \( N \times N \) matrix independent of \( X_N \), the eigenvalue distributions of \( D_N \) and \( Y_N \) having limits, then \( X_N \) and \( Y_N \) are asymptotically {\it free} in the sense of free probability theory as \( N \to \infty \). In particular, the empirical eigenvalue distribution of \( X_N+Y_N \) tends to the {\it free convolution} of the limiting distributions of \( X_N \) and \( Y_N \), an operation which plays a role analogous to classical convolution in probability theory. 
This result has profound implications in {\it random matrix theory, operator algebras, and noncommutative information theory}, as it provides a powerful tool to compute spectral distributions of large random matrices using free probability techniques.

\section{Factors and geometry}\label{factgeom}

\begin{quote}
{\it ``The secrets of eternity, neither you know nor I,\\
The riddle of this mystery, neither you read nor I.\\
Behind the veil lies our whispered exchange,\\
And when the veil falls—neither you remain, nor I."}  \\
--- Omar Khayyam

\end{quote}

During the 1970s, Michael Atiyah introduced von Neumann factors of type~$\mathrm{II}_1$ into index theory, revealing a deep connection between operator algebras and the topology of manifolds.  In his celebrated paper written in honor of Henri Cartan, Atiyah considered a regular covering of a compact manifold $M$ by a non-compact manifold $\widetilde M$ with deck transformation group~$\Gamma$.  The $L^2$-cohomology of $\widetilde M$, computed with respect to the lifted differential operators, carries a natural action of~$\Gamma$ and hence becomes a module over the group von Neumann algebra~$L(\Gamma)$, which is a factor of type~$\mathrm{II}_1$ when $\Gamma$  has infinite conjugacy classes.  Atiyah observed that the kernels and cokernels of elliptic operators on $\widetilde M$ generally have infinite classical dimension, yet possess a well-defined \emph{continuous dimension} given by the von Neumann trace on~$L(\Gamma)$.  Remarkably, he proved that the index computed ``upstairs'' on the covering, using these von Neumann dimensions, coincides with the usual integer index of the operator ``downstairs'' on the compact base manifold~$M$.  This result not only extended the index theorem to infinite coverings but also introduced $L^2$-cohomology and von Neumann dimensions as fundamental tools in global analysis and topology. 

\medskip

Atiyah had already remarked that the von Neumann dimensions appearing in his $L^2$-index theorem behave like ordinary dimensions in every formal respect, yet a striking question remained open: could these \emph{continuous dimensions}, and in particular the $L^2$-Betti numbers of a manifold,  ever take values other than rational numbers?  For a long time no examples were known, and all computed cases yielded rational values, lending weight to the conjecture that the $L^2$-Betti numbers of closed manifolds might always be rational.  Only decades later was this expectation disproved.  Tim Austin first answered Atiyah’s question (arXiv 2009, \emph{Proc.\ Lond.\ Math.\ Soc.}~\textbf{107} (2013), no.~6, 1424-1448).  In a remarkable development, Pichot, Schick, and Żuk, following his method, constructed closed manifolds whose $L^2$-Betti numbers are not merely irrational but even \emph{transcendental} (\emph{J.\ Lond.\ Math.\ Soc.}~(2)~\textbf{92} (2015), no.~2, 371-392), thereby providing an explicit answer to Atiyah’s long-standing question.  Their work demonstrated that the theory of von Neumann dimensions, first used by Atiyah to extend the index theorem to infinite coverings, reaches far beyond its original analytical context into the arithmetic fabric of topology itself.

\medskip 

Building on Atiyah’s use of type~$\mathrm{II}_1$ factors in index theory, Alain Connes extended these ideas to the setting of measured foliations through his \emph{longitudinal index theorem}.  In this framework, one studies a manifold endowed with a foliation whose leaves carry an elliptic differential operator acting along the leaf directions.  When the foliation is ergodic with respect to a transverse invariant measure, the von Neumann algebra generated by the leafwise action of the holonomy groupoid is typically a factor of type~$\mathrm{II}_\infty$.  The continuous dimension in this context arises from the transverse measure itself: its evaluation on closed transversals yields positive real numbers which, instead of counting discrete points, measure the \emph{density} of a discrete subset within a generic leaf.  The index of a longitudinal elliptic operator is then expressed in terms of these von Neumann dimensions, leading to a numerical invariant that depends smoothly on the transverse measure.  A crucial geometric ingredient in Connes’s formula is the closed de Rham current introduced by Ruelle and Sullivan, which encodes the transverse measure as a homological object: the analytic index equals the pairing of this Ruelle-Sullivan class with a characteristic cohomology class built from the symbol of the operator and the Todd class of the foliation.  In this way, Connes unified von Neumann’s continuous dimension, Atiyah’s $L^2$-index theory, and the differential geometry of foliations into a single conceptual structure linking analysis, topology, and ergodic theory.

\medskip

At this stage one might still fear that von~Neumann factors of type~$\mathrm{III}$ would remain a distant curiosity, disconnected from mainstream mathematics.  This is not the case, as shown by the construction introduced by Connes of the von~Neumann algebra $W(V,F)$ canonically associated with a foliated manifold $(V,F)$.  This algebra can be viewed as the space of \emph{random operators}, that is, bounded measurable families $(T_\ell)$ indexed by the leaves~$\ell$ of the foliation, where each operator $T_\ell$ acts on the Hilbert space $L^2(\ell)$ of square-integrable half-densities on the leaf.  Two such families are identified when they agree almost everywhere with respect to the Lebesgue measure class, and the algebraic operations are defined pointwise:
\[
 W(V,F)\;=\;\bigl\{(T_\ell)\;\bigm|\; T_\ell\in B(L^2(\ell))\bigr\},
\]
with addition and composition taken leafwise.  The resulting von~Neumann algebra reflects both the geometry of the foliation and the statistical behavior of its leaves.  Geometric examples show that this construction naturally leads to the most exotic factors in the Murray-von~Neumann classification: a prototype is provided by the Anosov foliation of the unit tangent bundle of a compact Riemann surface of constant negative curvature, whose associated algebra $W(V,F)$ is the hyperfinite factor of type~$\mathrm{III}_1$.  In this way, type~$\mathrm{III}$ factors emerge not as abstract anomalies but as natural invariants of dynamical systems arising from geometry.

\medskip

The construction of the von~Neumann algebra associated with a foliation captures only the \emph{measure-theoretic} aspect of the space of leaves.  Yet such leaf spaces, although often singular and highly non-Hausdorff, inherit from the ambient manifold~$V$ a far richer topological and differential-geometric structure.  Understanding and encoding this additional structure required going beyond the measure-theoretic setting of von~Neumann algebras.  This realization provided one of the fundamental motivations for the development of \emph{noncommutative geometry}, in which the algebra of random operators is replaced by more flexible constructions such as groupoid $C^*$-algebras and cyclic cohomology, which are capable of expressing simultaneously the analytical, topological, and geometric features of spaces too wild to be treated by classical means.

\section{Algebraic quantum field theory}
 Algebraic quantum field theory (AQFT) provides a rigorous mathematical formulation of quantum field theory (QFT), addressing the interplay between quantum mechanics, special relativity, and operator algebras. Unlike traditional formulations based on Lagrangians or path integrals, AQFT emphasizes the algebraic structure of local observables and their commutation relations. Despite its attractive features, AQFT has failed to produce explicit, non-trivial interacting models in physically relevant spacetimes (e.g., 3+1-dimensional Minkowski space).
While successful models exist in 1+1 and 2+1 dimensions (e.g., conformal field theories, integrable models), no rigorous construction of the Standard Model or any part of it exists in the AQFT setting.

\medskip 

AQFT shifts the focus from quantum fields themselves (which are often problematic due to their singular nature) to the algebras of local observables associated with regions of spacetime. This approach provides a powerful framework for understanding fundamental properties of QFT, especially in situations where conventional methods (like perturbative expansions or Fock space constructions) encounter difficulties, such as in curved spacetimes or for interacting theories beyond perturbation.
At the heart of AQFT lies the concept of nets of von Neumann algebras and the Haag-Kastler axioms, which formalize the locality, causality, and symmetry properties of quantum fields. Let us explain this briefly. 
In AQFT, the observables of a quantum field theory are organized as a  {\it net} of von Neumann algebras associated with spacetime regions. Formally, a net is a map:
\begin{equation*}
\mathcal{O} \mapsto \mathcal{A}(\mathcal{O}),
\end{equation*}
where:
\begin{itemize}
    \item $\mathcal{O}$ is an open, bounded region of spacetime (typically in Minkowski space),
    \item $\mathcal{A}(\mathcal{O})$ is a von Neumann algebra of bounded operators on a Hilbert space $\mathcal{H}$, representing the local observables measurable within $\mathcal{O}$.
\end{itemize}
The net satisfies several key properties that encode the physical principles of locality and causality, formalized through the  {\it Haag-Kastler axioms}.
 These axioms impose algebraic and geometric constraints on the net $\mathcal{A}$, ensuring its compatibility with the principles of quantum mechanics and special relativity.
\begin{itemize}
\item Isotony: The inclusion of regions in spacetime corresponds to the inclusion of algebras:
\begin{equation*}
\mathcal{O}_1 \subseteq \mathcal{O}_2 \implies \mathcal{A}(\mathcal{O}_1) \subseteq \mathcal{A}(\mathcal{O}_2).
\end{equation*}

\item  Locality (or Commutativity): If two spacetime regions are spacelike separated ($\mathcal{O}_1 \perp \mathcal{O}_2$), the corresponding algebras commute:
\begin{equation*}
[\mathcal{A}(\mathcal{O}_1), \mathcal{A}(\mathcal{O}_2)] = 0.
\end{equation*}

\item  Covariance: The net is invariant under the action of the Poincar\'{e} group $\mathcal{P}$:
\begin{equation*}
U(g) \mathcal{A}(\mathcal{O}) U(g)^{-1} = \mathcal{A}(g\mathcal{O}),
\end{equation*}
where $g \in \mathcal{P}$, $U(g)$ is a unitary operator representing the symmetry transformation, and $g\mathcal{O}$ is the transformed region.

\item Vacuum State and Reeh-Schlieder Property:  There exists a vacuum vector $\Omega \in \mathcal{H}$ that is invariant under the Poincar\'{e} group and cyclic for the net:
\begin{equation*}
\overline{\mathcal{A}(\mathcal{O}) \Omega} = \mathcal{H}.
\end{equation*}

\item   Additivity: The algebra associated with a union of regions is generated by the corresponding algebras:
\begin{equation*}
\mathcal{A}\left(\bigcup_i \mathcal{O}_i\right) = \bigvee_i \mathcal{A}(\mathcal{O}_i),
\end{equation*}
where $\bigvee$ denotes the smallest von Neumann algebra containing all the individual algebras.

\item  Energy Spectrum: The generator of time translations has a positive spectrum, reflecting the stability of the vacuum.

\end{itemize}

The emergence of type III algebras in quantum field  theory  dates back to the 1960s and the pioneering work of Araki and Woods.
Within the framework of algebraic quantum field theory, Rudolf Haag, together with Sergio Doplicher and John Roberts, developed from 1969 to 1974 a profound theory of \emph{superselection sectors}, providing a structural understanding of the possible types of charged states in quantum field theory.  In this approach, one associates to every bounded region of spacetime a local algebra of observables, and physical states are described by positive linear functionals on the global algebra obtained as the inductive limit of these local algebras.  Different sectors correspond to inequivalent irreducible representations of the observable algebra that cannot be connected by operations confined to a bounded region—hence the term \emph{superselection}.  Haag, Doplicher, and Roberts showed that the collection of these representations carries the structure of a symmetric tensor $C^{*}$-category, in which the composition and exchange of localized charges obey precise algebraic rules.  Most remarkably, two decades later, Doplicher and Roberts reconstructed from purely categorical data a compact gauge group whose continuous unitary representations classify the possible superselection sectors (Invent. Math. 1989, Comm. Math. Phys. 1990).  In this way the Doplicher-Haag-Roberts (DHR) analysis revealed that internal symmetries and gauge groups need not be introduced by hand but emerge naturally from the algebraic and locality principles of quantum field theory itself.

\medskip

More recent contributions, while still speculative and theoretical,   have significantly expanded the scope of AQFT, linking modular theory and von Neumann algebras to quantum gravity and black hole thermodynamics. These insights continue to shape our understanding of spacetime and entanglement, highlighting the interplay between operator algebras  and fundamental physics.

\section{Factors and the emergence of time}

After his thesis work, Connes had always kept in the back of his mind the surprising role of the intrinsic time evolution of factors, unique up to inner automorphisms. Algebraic quantum field theory gives good instances of this time evolution, but somehow there always was a frustration coming from the lack of a fundamental problem in physics in which the appearance of time could emerge in this manner. This situation changed in 1994 when Connes spent the winter at the Newton Institute for a semester dedicated to gravity. He went there in the hope of getting more familiar with the Einstein theory.  One day he was surprised by the title of an announced lecture by Carlo Rovelli. The title of the lecture was ``We know what quantum spacetime is." So Connes went to the lecture ready to harshly argue that this was a presumptuous announcement, and indeed the lecture faced his  fierce criticism. But afterwards a friendly discussion began and lasted all  afternoon until the dinner which was traditionally organized in the Newton Institute. During the dinner at some point Connes mentioned  his old dream that there could be a connection between the intrinsic time evolution of factors and time as we experience it and as it enters  physics. At this point Carlo Rovelli, who was sitting next to him,  left the dinner table silently and only reappeared a few minutes later having in his hands a paper which he had written and published in 1993, in  Class. Quantum Gravity 10 (1993) 1549-1566, and whose title is ``Statistical mechanics of gravity and the thermodynamical origin of time." The abstract of his paper is as follows:\newline

{\bf Abstract}:  {\it The lack of a statistical and thermodynamical theory of the gravitational field is pointed out. The possibility of developing such a theory is discussed, as well as its theoretical and cosmological relevance. The connection between this problem and the problem of physical time in (compact space) general relativity is emphasized. The idea that a preferred physical time variable is singled out by the statistical properties of the state is proposed. A scheme for a generally covariant statistical thermodynamics is put forward, by extending the Gibbs formalism to the presymplectic, or constrained, dynamical systems. This scheme is based on three equations. The first characterizes any statistical state; the second is the definition of a vector flow in terms of the statistical state; the third is an intrinsic definition of equilibrium. The vector flow of an equilibrium state is denoted thermodynamical time, and the suggestion is made that thermodynamical time is the internal time that carries all the `common sense' characterizations of the notion of time. Finally, it is suggested that the issue of the second law of the thermodynamics could be reconsidered within this generally covariant framework.} \newline

In his analysis of the ``problem of time'' in quantum gravity, Carlo Rovelli emphasized that the notion of time itself becomes ambiguous once general covariance is taken seriously, and he identified three distinct difficulties that must be faced.

\medskip 

 \emph{First}, the construction of equilibrium thermodynamics requires a preferred internal time with respect to which evolution can be defined.  In general relativity, however, the canonical Hamiltonian vanishes as a consequence of reparametrization invariance: the theory is formulated on a presymplectic, rather than a standard Hamiltonian, phase space.  To recover the usual Gibbs description one would need to deparametrize the system by selecting a specific internal time variable—a choice for which there is no canonical justification.

\medskip 

   \emph{Second}, when the gravitational field is known only in a statistical or macroscopic sense, the underlying light‑cone structure of spacetime undergoes fluctuations, and no definite timelike direction can be determined.  In such ``hot'' gravitational regimes, the very geometry that distinguishes past from future becomes indeterminate, forcing the use of internal dynamical variables as clocks. 

\medskip 

    \emph{Third}, if any dynamical variable might a priori serve as an internal time, it remains to be explained why ordinary experience singles out a special temporal direction, the ``common‑sense'' time of our macroscopic world. 

\medskip 

     These interrelated obstacles motivate the search for a more intrinsic origin of temporal flow—an idea that culminates in the \emph{thermal time hypothesis}, where time emerges from the statistical state of the system rather than being postulated a priori. More precisely Rovelli writes: 
     \begin{quote}
     A solution: thermodynamical time. The idea that we propose is the thermodynamical origin of time.  We have seen that the definition of a Gibbs statistical state depends on the choice of a preferred internal time. The idea that we put forth is that this logic can be reversed. We propose that it is precisely the statistical state of the system that determines which variable is the preferred internal time variable. In other words, there is no universal preferred internal time, but once a statistical state is given, then this statistical state defines a particular time variable. The time variable determined in this way is denoted thermodynamical time.	
     \end{quote}

Rovelli pointed out that even at the semiclassical level an intimate link exists between a statistical state and the notion of temporal evolution.  If $\rho$ denotes a statistical density on phase space, the vector field that generates the flow of time is proportional to the Hamiltonian vector field of $\ln\rho$.  In other words, the very flow governing the evolution of observables can be read off from the state itself: an equilibrium state already encodes its own intrinsic notion of time.  This observation suggests that time need not be introduced as an external parameter but may instead emerge from the statistical structure of the physical system.  On this basis, Rovelli proposed that for systems lacking any predefined notion of time, such as generally covariant theories, the appropriate temporal flow should be extracted from the state that describes the system’s equilibrium.  To do so, however, one requires an intrinsic definition of equilibrium, independent of any prior time variable, a question that leads naturally to the formulation of the \emph{thermal time hypothesis}.\newline

When Connes saw the equation that Rovelli had written in his paper, \ie the fact that the flow of time is proportional to the Hamiltonian vector field of $\ln\rho$, he immediately recognized the semiclassical limit of the KMS condition! Thus one can elevate the equation to the quantum regime, and the Tomita-Takesaki theorem asserts that a faithful normal state $\varphi$ uniquely determines a one-parameter group of automorphisms $\sigma_t^\varphi$ of the algebra of observables.  Roughly, the state $\varphi$ sees the algebra as ``thermal" at inverse temperature $\beta=1$. One can interpret the noncommutativity $\varphi(yx) \neq \varphi(xy)$ as being resolved by the imaginary time shift $\sigma_{-i}^\varphi$. Variability (noncommutativity) drives the time evolution. Moreover the uniqueness of this evolution modulo inner automorphisms shows that it is intrinsic to the noncommutative nature of the observables, not the specific observer.  A. Connes and C.  Rovelli then wrote a joint paper in which they elevate the thermal time hypothesis to the quantum level. It is entitled {\it Von Neumann algebra automorphisms and time-thermodynamics relation in generally covariant quantum theories} and was published in 1994, in
 Classical and Quantum Gravity, Volume 11, Number 12.\newline
 
 There is an enormous gain in passing from the semiclassical level to the quantum level. Indeed, the semiclassical level requires a symplectic form and a whole formalism in order to formulate the equation that Carlo Rovelli had written relating the state and the time evolution. In the quantum regime, one just needs to consider  the von Neumann algebra of the physical observables. Moreover, one has the general result of the Tomita-Takesaki theory, which ensures that given a faithful normal state, one will  automatically get, uniquely, a 
one-parameter group of automorphisms fulfilling the KMS condition.\newline

One may naturally inquire into the selection of the specific state $\varphi$ that generates the thermal time flow $\sigma_t^\varphi$. In this context, James Hartle’s quantum cosmology offers a decisive physical grounding: he proposes that the observed `passing of time' is not an intrinsic feature of the laws of motion, but a consequence of the universe's specific initial conditions. In our reading, these initial conditions effectively fix the state $\varphi$ in the algebraic formulation: the Big Bang did not merely establish the large-scale geometry, but selected a particular density matrix for the cosmic fields. The ubiquity of the 3 K cosmic microwave background is the empirical signature that this primordial state acts as a KMS state at the cosmological scale, and Rovelli showed that the thermal time defined by this radiation is the conventional Friedmann-Robertson-Walker time (``The statistical state of the universe'', Class. Quantum Gravity 10 (1993) 1567-1578). This equilibrium does not contradict the low entropy of the origin: matter and radiation were in thermal equilibrium, but the early universe was almost homogeneous, so that the entropy of the gravitational field, and with it the total entropy, was far below its maximum. Consequently, in our reading, the abstract modular automorphism group of the Connes-Rovelli hypothesis is physically realized as the thermodynamic flow determined by the universe's low-entropy origin. Read in this way, Hartle’s proposal anchors the algebraic emergence of time to the concrete thermodynamic history of the cosmos, identifying the persistence of time with the modular flow of the universe's initial boundary condition.

\medskip 
 
We shall now go further and investigate at the philosophical level the very notion of variability. 
 At the mathematical level, to obtain a notion of real variables in which the discrete variables coexist with continuous ones,  one is  led  to the quantum formalism in which real variables are encoded as selfadjoint operators. 

  \begin{figure}[H]
\begin{center}
\includegraphics[width=0.95\textwidth]{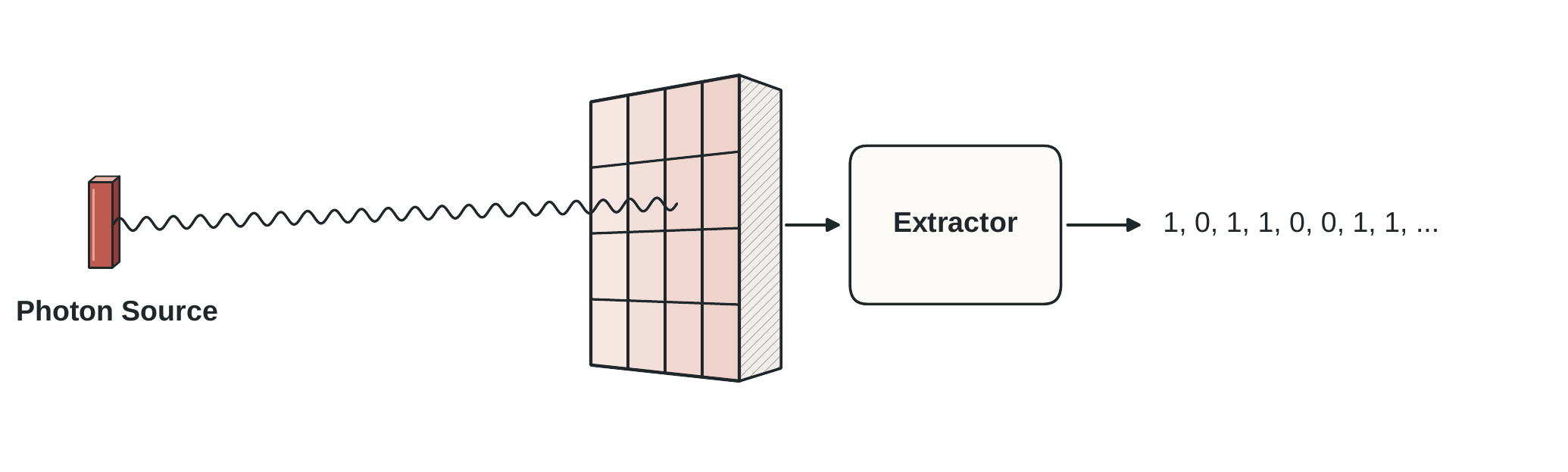}
\end{center}
\caption{Quantum random number generator.}
\end{figure}

In physics one can ask, in what sense is variability inherent to the quantum? Let us explain how the fundamental novelty of quantum physics is that it really gives the notion of variability its full meaning! Indeed, when we observe the result of an experiment, such as the point of impact on a target of a particle that passes through a slit whose aperture is approximately the same as the wavelength of the particle, not only can we not  predict the result, but above all we cannot even reproduce the result! The randomness that is present is inherent in quantum physics. 
The irreducible indeterminacy characteristic of quantum theory is not a matter of experimental limitation but an intrinsic feature of the physical world.  This point is vividly demonstrated by the generator built in 2014 by Nicolas Gisin and his collaborators in Geneva\footnote{B. Sanguinetti, A. Martin, H. Zbinden, and N. Gisin, {\it Quantum Random Number Generation on a Mobile Phone}, Physical Review X, 4(3), 031056, 2014.}, designed to generate genuine random numbers from quantum processes.  In this device, a light-emitting diode illuminates the image sensor of a camera, such as that of a mobile phone, and the number of photons detected by each pixel is recorded.  Because quantum mechanics assigns only probability amplitudes to the photon’s path, the sequence of detection results, once passed through an extractor, forms a stream of random bits that cannot be predicted or reproduced, even in principle.  In practice, such quantum random number generators provide a visible manifestation of quantum variability: every bit in the sequence reflects a fundamental choice made by nature itself, illustrating that indeterminacy is woven into the very fabric of physical reality, not merely a by‑product of incomplete knowledge or measurement imperfections.

\medskip 

At the philosophical level there is something quite satisfactory in the variability of the quantum mechanical observables. Usually,  when we are pressed to explain what is the cause of the variability in the external world, the answer that comes naturally to the mind is just: the passing of time\endnote{One of us (AC) remembers  that once when he  was at the Lyc\' ee Thiers, in a preparatory class for the grandes \' ecoles, in Marseille,  his  teacher asked him one day to go to the blackboard and, instead of asking him  to solve an equation, he made a gesture with his hand that looked like a big Z, and then he asked: ``Mr. Connes, what is the parameter?"  Connes   thought about it and, after a while,   told him, ``Time." And that was the answer the teacher  was waiting for! }.
But precisely the quantum world provides a more subtle answer since the reduction of the wave packet, which happens in any quantum measurement, is nothing else but the replacement of a {\it q-number}  by an actual number which is chosen among the elements in its spectrum. Thus there is an intrinsic variability in the quantum world which is so far not reducible to anything classical. The results of observations are intrinsically variable quantities, and this to the  point that their values cannot be reproduced from one experiment to the next, but,  when taken together, form a q-number.

\medskip

Quantum randomness, however, is not simply a collection of uncorrelated events occurring independently at spacelike separated points.  The phenomenon of \emph{entanglement}, discussed in more detail  in Section \ref{sectentang}, reveals that the outcomes of quantum measurements performed on distinct subsystems can display correlations that defy any classical explanation.  What Einstein famously dismissed as a ``spooky action at a distance'' has been confirmed with extraordinary precision in modern experiments.  In a series of tests led by Nicolas~Gisin and his collaborators in Geneva, pairs of photons were produced in an entangled state and sent along optical fibers to distant detectors.  The measurement results exhibited correlations violating Bell inequalities, in agreement with quantum theory and incompatible with any local hidden-variable model.  The inferred lower bounds on the speed of a hypothetical influence establishing these correlations, defined in a privileged reference frame, exceed the speed of light by at least four orders of magnitude, demonstrating that quantum entanglement connects measurement outcomes in a way that transcends ordinary relativistic causality, although no signal goes faster than light.  Thus, while individual quantum events are intrinsically random, their collective structure reveals a deeper level of organization, namely a nonlocal coherence that is one of the most striking signatures of the quantum world.

\medskip 
What we claim is that this inherent quantum variability is more fundamental than the variability due to the passage of time. 
It is worth emphasizing that our habitual association of variability with the passage of time is largely a consequence of the way physical theories are formulated.  Because the fundamental equations of physics are written in evolutionary form, expressing the derivative of an observable with respect to time as a function of other physical quantities, we naturally come to regard time as the ultimate source of change.  Our very perception of dynamical phenomena is shaped by this mathematical convention: whenever something varies, we instinctively interpret the variation as unfolding \emph{in time}.  Yet this association, so deeply ingrained in both our intuition and our formalism, may conceal a more subtle relation between change and temporal flow, one that modern physics invites us to reconsider.

\medskip

Thanks to the ``God‑given'' time evolution associated with type~$\mathrm{III}$ factors, we possess a powerful mathematical framework that directly addresses the fundamental question:
\begin{center}
\textbf{How can time emerge from quantum variability?}
\end{center}
 The ultimate goal is to understand in what  sense,

\begin{quote}
\begin{center}
                         {\bf ``The quantum variability is the tick-tock  of the divine clock"}
\end{center}
\end{quote}

A possible starting point is the following. Consider the full quantum universe. If we could access the totality of this system, observing every correlation, every entangled pair, the entire Hilbert space, we would describe it by a pure state $|\Psi\rangle$. In this complete view, the state is static (or obeys a trivial constraint $H|\Psi\rangle = 0$). There is no entropy, no ignorance, and consequently, no flow of time. Total knowledge results in a frozen eternity.

Time emerges the moment we admit our limitation. We are not external observers of the universe; we are subsystems embedded within it. We only have access to a local algebra of observables, a subfactor of the full reality, on which the pure state restricts to a statistical state. By virtue of this restriction, we are blind to the environment coupled to our subsystem. This act of restriction, this ``forgetting" of the environment, is the genesis of the clock.

\medskip 

  What remains elusive, however, lies at the interface of physics and philosophy: we still lack a clear image of how to encode and interpret the deeper level of organization revealed by entanglement in the quantum  world.

\medskip

\section{The embedding problem}

\begin{quote}
{\it ``We now construct an approximate imbedding of N in R. Apparently such an imbedding ought to exist for all II$_1$ factors because it does for the regular representation of free groups."}\footnote{Connes, A. (1976). Classification of injective factors. Cases II$_1$, II$_{\infty}$, III$_\lambda$, $\lambda \neq 1$. Annals of Mathematics, 104(1), 73-115.}
\end{quote}

The {\it Connes Embedding Problem} (CEP),  posed by Alain Connes in 1976, stood for over four decades as one of the most profound and challenging open questions in the theory of operator algebras, specifically in the realm of von Neumann algebras. It seamlessly intertwined deep concepts from functional analysis, quantum mechanics, and even model theory, promising a unifying framework for various  disparate mathematical phenomena. Its recent negative resolution, achieved by a team of computer scientists, represents a major interdisciplinary triumph, demonstrating the unexpected power of computational complexity theory to resolve long-standing mathematical conjectures.

\medskip 

To appreciate the CEP, one must first grasp the fundamental objects it concerns: type II$_1$ factors.
Let us recall that type II$_1$ factors are a particularly fascinating class of von Neumann algebras. They are infinite-dimensional but possess a unique, finite, normal, faithful, tracial state. This trace, denoted $\tau$, assigns a ``size" to elements of the algebra, analogous to probability in classical measure theory. Crucially, $\tau(xy) = \tau(yx)$ for all elements $x, y$ in the algebra. The existence of such a trace implies that these algebras behave somewhat like finite-dimensional matrix algebras, even though they are infinite-dimensional.
The most important example of a type II$_1$ factor is the  {\it hyperfinite II$_1$ factor},  denoted $\mathcal{R}$. This factor can be thought of as the weak closure of the union of an ascending sequence of finite-dimensional matrix algebras $M_{n_1}(\mathbb{C}) \subset M_{n_2}(\mathbb{C}) \subset \dots$, in the representation given by the normalized trace. It serves as a universal object in many contexts, playing a role akin to that of the rational numbers in the real number system. Moreover, it embeds in every type II$_1$ factor.

\medskip 

The Embedding Problem  asks a seemingly simple question: Does every separable type II$_1$ factor embed into an ultrapower of the 
hyperfinite II$_1$ factor $\mathcal{R}$? Let us recall that 
a type II$_1$ factor is called separable when it can act faithfully on a separable Hilbert space (equivalently, when its predual is separable). Also,   
 embedding here refers to a trace-preserving, normal, unital $*$-homomorphism. This means it preserves the algebraic structure, the adjoint operation, the identity element and the trace, and is continuous in a specific operator topology. Finally,  an 
ultrapower of $\mathcal{R}$, denoted $\mathcal{R}^\omega$,  is  a sophisticated construction from model theory. Roughly, an ultrapower is formed by taking an infinite product of copies of $\mathcal{R}$ and then quotienting by a certain ideal determined by an ultrafilter $\omega$. This process creates a ``non-standard" version of $\mathcal{R}$ that retains many of its first-order properties. The ultrapower is itself a type II$_1$ factor.

\medskip 

In essence, the CEP asks whether every ``tracial" von Neumann algebra (type II$_1$ factor) can be approximated, in a very specific and strong sense, by the canonical and well-understood hyperfinite II$_1$ factor. A positive answer would have implied that all separable type II$_1$ factors share the same ``universal theory" as $\mathcal{R}$, meaning they satisfy the same universal sentences in a certain formal language.

What made the Connes Embedding Problem so central to operator algebras was its astonishing number of equivalent formulations across diverse fields of mathematics and theoretical physics. This web of equivalences meant that a solution to CEP would have immediate and profound implications for numerous other conjectures. Key equivalences and implications include:

\medskip 

1.  Kirchberg's QWEP Conjecture ($C^*$-algebras):  This conjecture in $C^*$-algebra theory asks whether every $C^*$-algebra is a quotient of a $C^*$-algebra with the ``weak expectation property" (WEP). This property is a weak form of injectivity: a $C^*$-algebra $B\subset B(\mathcal{H})$ has it when some unital completely positive map from $B(\mathcal{H})$ to the bidual $B^{**}$ of $B$ is the identity on $B$.

\medskip 

2.  Tsirelson's Problem (Quantum Information Theory): This problem, arising from the study of quantum correlations in Bell inequalities, asks whether the set of quantum correlations that can be generated by local measurements on a bipartite quantum system with commuting observables (denoted $C_{qc}$) is the same as the closure of the set of correlations achievable using finite-dimensional tensor product systems (denoted $C_{qa}$). The first set allows commuting observables on Hilbert spaces of any dimension, while the second consists of the limits of finite-dimensional tensor product correlations. If $C_{qc} = C_{qa}$, Tsirelson's Problem would have a positive answer.

\medskip 

3.  Existence of Microstates (Free Probability): Connes embedding is related to the existence of ``microstates" for tuples of non-commuting operators, a concept crucial in Voiculescu's free probability theory, which extends classical probability to non-commuting random variables.

\medskip 

4.  Hyperlinearity of Groups (Geometric Group Theory): A positive answer to CEP would imply that all countable discrete groups are ``hyperlinear," meaning their group von Neumann algebras embed into $\mathcal{R}^\omega$.

\medskip 

For decades, many mathematicians had a vague intuition that CEP might have a positive answer, given the ubiquity of $\mathcal{R}$ and its approximating properties. However, in a stunning development in  January 2020, a team of computer scientists---Zhengfeng Ji, Anand Natarajan, Thomas Vidick, John Wright, and Henry Yuen---announced a negative resolution to the Connes Embedding Problem. Their proof was not direct but came as a corollary of a monumental result in quantum computational complexity theory: the equality MIP* = RE.
Let's break down this groundbreaking result:

\medskip 

MIP (Multi-Prover Interactive Proofs): This is a classical complexity class. It describes languages (decision problems) that can be decided by a probabilistic polynomial-time verifier interacting with multiple computationally unbounded provers. The provers cannot communicate with each other during the interaction. A famous result by Babai, Fortnow, and Lund showed that MIP = NEXP (Non-deterministic Exponential Time), meaning multi-prover classical proof systems are incredibly powerful.

\medskip

MIP* (Multi-Prover Interactive Proofs with Shared Entanglement): This is the quantum analogue of MIP. Here, the multiple provers are allowed to share an arbitrarily large amount of  entanglement  before  the interaction with the verifier begins. They still cannot communicate during the interaction. The question is: how much more powerful does shared entanglement make these proof systems?

\medskip 

RE (Recursively Enumerable languages): This is the class of all languages for which there exists a Turing machine that halts and accepts exactly the strings in the language. Essentially, these are all the ``computable" problems (in the sense that if a solution exists, a Turing machine can find it, though it might run for an arbitrarily long time). The  Halting Problem (determining if an arbitrary Turing machine will halt on a given input) is a canonical example of an RE-complete problem, meaning it is in RE and every other RE problem can be reduced to it. Crucially, RE is known to contain problems that are  undecidable---problems for which no algorithm can always provide a correct answer.

\medskip 

The  MIP* = RE result states that two provers, sharing entanglement, can convince a classical verifier of the answer to any recursively enumerable problem. This is astonishing because it means that quantum entanglement allows for interactive proof systems to be as powerful as unrestricted computation, including solving problems that are famously undecidable in the classical setting (like the Halting Problem, if ``solving" means convincing a verifier with high probability).

 \medskip 

The connection between MIP* = RE and the Connes Embedding Problem is highly intricate and passes through Tsirelson's Problem:

\medskip
 
1.  Tsirelson's Problem and Game Theory: The core of the connection lies in interpreting the optimal success probability of certain multi-prover games as related to the sets of quantum correlations $C_{qc}$ and $C_{qa}$ in Tsirelson's Problem. Specifically, the supremum of the winning probability for a two-prover game with shared entanglement (related to the MIP* complexity class) corresponds to a value known as the ``entangled value" of the game.

\medskip

2.  Undecidability of the Entangled Value:  A direct consequence of MIP* = RE is that deciding whether the entangled value of certain games is $1$ or at most $1/2$ is undecidable; in fact, it is equivalent to the Halting Problem. This means there's no algorithm that can reliably determine the supremum of the winning probability for all such games.

\medskip 

3.  Separation of $C_{qc}$ and $C_{qa}$: The entangled value of a game can be approximated from below, by enumerating strategies using finite-dimensional entanglement, while its value over strategies with commuting observables can be approximated from above, by effective upper bounds. If Tsirelson's Problem had a positive answer ($C_{qc} = C_{qa}$), these two values would coincide, so that the two approximations would converge to the same number and would decide, for every game, whether its entangled value is $1$ or at most $1/2$, hence the Halting Problem. Since the Halting Problem is undecidable, $C_{qa}$ is strictly smaller than $C_{qc}$. This provides a negative answer to Tsirelson's Problem.

\medskip 

4.  Tsirelson's Problem Implies Connes Embedding Problem:  The final crucial step, established through a series of equivalences by Kirchberg and others, is that a negative answer to Tsirelson's Problem (i.e., $C_{qc} \neq C_{qa}$) implies a negative answer to the Connes Embedding Problem. The precise technical details involve mapping properties of quantum correlations to properties of operator algebras, specifically showing that if $C_{qc} \neq C_{qa}$, then there exists a type II$_1$ factor that cannot be embedded into an ultrapower of $\mathcal{R}$.

\medskip 

The negative resolution of the  CEP  has sent ripples throughout operator algebras  and theoretical computer science:

\medskip 

Operator Algebras: It definitively settles a foundational question, forcing a re-evaluation of assumptions and research directions. It implies that the class of separable type II$_1$ factors is richer and more complex than previously hoped, with some factors being inherently ``more non-approximable" by the hyperfinite factor.

\medskip 

Quantum Information Theory: The MIP* = RE result fundamentally reshapes our understanding of the power of entanglement in distributed computation and the limits of quantum correlations. It highlights a profound discrepancy between correlations obtained as limits of finite-dimensional tensor product systems and those achievable with commuting observables.

\medskip 

Logic and Computability: The connection between operator algebras and computability theory, previously hinted at, is now firmly established. It demonstrates that deep questions in operator algebras can be resolved by tools from theoretical computer science. It also encourages further exploration of the boundary between decidable and undecidable problems in quantum complexity.

\medskip

 \newpage
\theendnotes
\setcounter{endnote}{0}

\chapter{Entropy through time}
\label{EntropyChapter}

\begin{quote}
{\it ``My greatest concern was what to call it. I thought of calling it ‘information,’ but the word was overly used, so I decided to call it ‘uncertainty.’ When I discussed it with John von Neumann, he had a better idea. Von Neumann told me, ‘You should call it entropy, for two reasons. In the first place your uncertainty function has been used in statistical mechanics under that name, so it already has a name. In the second place, and more important, no one knows what entropy really is, so in a debate you will always have the advantage.'\,''} \\
--- Claude Shannon\endnote{Quoted in: M. Tribus, E.C. McIrvine, Energy and information, Scientific American, 225 (September 1971).}
\end{quote}

The concepts of {\it energy}  and {\it entropy}  are central to the first and second laws of thermodynamics, respectively. Both emerged as foundational ideas in 19th-century physics, though energy, as both a word and a concept, has a much longer history.
While energy is widely recognized and intuitively understood, appearing daily in countless conversations and contexts, entropy remains far less familiar. It is a term that many people have never encountered, let alone grasped. Why is this so? One explanation lies in the nature of the concepts themselves. Energy is an ancient idea tied to motion, dynamics, and the principle of conservation of energy, with roots stretching back to the pre-industrial world. Its universality and simplicity make it accessible and relatable across a wide range of phenomena.
In contrast, entropy is an inherently modern concept, born out of the industrial revolution and the quest to improve   the efficiency of steam engines. Its significance lies in sophisticated and less tangible notions such as the {\it second law of thermodynamics, the arrow of time, irreversibility, complexity,} and {\it information.} These ideas require a deeper level of abstraction and are not as easily visualized or directly experienced in everyday life.
Thus, while energy speaks to fundamental and universal aspects of motion and conservation laws, entropy  ventures into the subtleties of systems, order, and transformation. Its complexity and modern origins contribute to its elusive nature, making it a concept that has yet to permeate everyday language and thought in the same way as energy does.

\medskip 

\section{A brief history of entropy and the second law}

\begin{quote}
{\it ``The law that entropy always increases — the second law of thermodynamics — holds, I think, the supreme position among the laws of Nature. If someone points out to you that your pet theory of the universe is in disagreement with Maxwell's equations — then so much the worse for Maxwell's equations. If it is found to be contradicted by observation — well, these experimentalists do bungle things sometimes. But if your theory is found to be against the second law of thermodynamics I can give you no hope; there is nothing for it but to collapse in deepest humiliation."}\\
--- Arthur Eddington\endnote{A.S. Eddington, The Nature of the Physical World, Cambridge University Press, 1928, p. 74.}
\end{quote}

The term entropy was coined by the German physicist Rudolf Clausius (1822-1888) in his groundbreaking 1865 paper on the mechanical theory of heat.\endnote{R. Clausius,    Ueber  verschiedene für die Anwendung bequeme Formen der Hauptgleichungen der mechanischen Wärmetheorie, Annalen der Physik und Chemie, 1865.} This paper was the ninth in a celebrated series of papers that Clausius wrote on  the foundations of thermodynamics between 1850 and  1865.  In these papers, he  provided the first mathematical formulation of the second law of thermodynamics, a principle originally discovered in a different form by the French physicist Sadi Carnot in the 1820s.
The word entropy is derived from the Greek {\it en}, meaning ``inside," and {\it trope,}  meaning ``transformation."  Desiring to mark the intimate connection between the magnitudes now termed energy and entropy, Clausius considered calling the latter its ``transformational content,'' but saw the advantage of coining a new designation, and therefore introduced the term entropy, fashioned in resemblance to ``energy,” as he himself explained in the following words:
{\it “… the two magnitudes to be denoted by these words [entropy and energy] are so nearly allied in their physical meanings, that a certain similarity in designation appears to be desirable.”}

\medskip 

While Clausius's work established entropy as a core concept of thermodynamics, thermodynamics itself remained a phenomenological theory, describing macroscopic systems without going  into the underlying microscopic mechanisms. A deeper understanding of entropy awaited the development of the kinetic theory of gases and statistical mechanics.
Shortly after Clausius's work, Ludwig Boltzmann introduced his own interpretation of entropy within the framework of the kinetic theory of gases. Boltzmann used this concept to formulate his celebrated H-theorem, which describes the tendency of systems to evolve toward thermodynamic equilibrium. This probabilistic notion of entropy became central to classical statistical mechanics and the ensemble theory developed by Josiah Willard Gibbs.
The probabilistic understanding of entropy also paved the way for its quantum mechanical generalization. In 1927, John von Neumann introduced the quantum version of entropy, which has since become a cornerstone of quantum statistical mechanics. Von Neumann’s definition bridged classical and quantum theories, extending the concept to  quantum states and systems.

\medskip 

The revival of entropy as a measure of information emerged during the electronic communication revolution of the 1940s, a period marked by rapid advances in telephony, radar, and early digital computing. In his seminal 1948 paper {\it A Mathematical Theory of Communication}, Claude Shannon introduced a quantitative framework for measuring the amount of information contained in a message source, reinterpreting entropy as a measure of uncertainty or information content, depending on the point of view. Mathematically, Shannon’s entropy shared the same formal structure as Boltzmann’s formula in statistical mechanics, replacing probabilities of microstates with probabilities of message symbols. Yet the conceptual shift was profound: while Boltzmann’s entropy measured physical disorder in thermodynamic systems, Shannon’s entropy captured the informational disorder of symbolic sequences, providing the theoretical foundation for coding theory, data compression, error correction, and ultimately the entire area of modern communication and data science. This unanticipated bridge between physics and information led to new interpretations of entropy in fields as diverse as cryptography, statistical inference, machine learning, and  probability theory.

\medskip 

This chapter explores the evolution of entropy through these  milestones, tracing it  from the work of Sadi Carnot to Clausius's thermodynamic formulation to Boltzmann's statistical mechanics, von Neumann's quantum generalization, and Shannon's information-theoretic perspective. Each interpretation has deepened our understanding of entropy and expanded its applications across physics, mathematics, and  information theory.

\section{Sadi Carnot and the `motive power of fire'}

As we said earlier,   entropy is an inherently more modern notion than energy. It  grew out of engineers' and scientists' efforts  to understand how to increase  the efficiency of the steam engines of the  industrial revolution. With Britain leading the industrial revolution, British engineers and inventors, starting in the early 18th century with Thomas Newcomen's   steam engine,  were making more and more efficient steam engines  while lacking a fundamental theory for heat engines.   This got the attention of French engineers  and theoretical physicists. They saw that France, a superpower at the time,   was  lagging behind England,  its main competitor. Luckily,  some among them  tried to understand
the steam  engine, and heat and temperature,   at a more fundamental level  rather than  building  better,  more efficient engines by trial and error and making fortunes!

\begin{figure}[H]
\begin{center}
\includegraphics[scale=1]{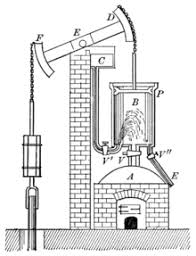}
\end{center}
\caption{The first practical steam engine. Thomas Newcomen's  atmospheric steam engine, 1712. It  was used to pump water out of mines.\label{SteamE} }
\end{figure}

One fundamental question was how to increase the efficiency of  steam engines,  and more importantly, whether  there is a  limit to the efficiency of  steam  engines.  It was in  trying to answer this question that one  of the most fundamental laws of nature  was discovered by a young French genius. A law whose applicability and domain of validity go far beyond  the workings of steam engines  and which has  the whole universe under its spell.  This is the second law of thermodynamics and the perpetual increase of entropy.   Strangely enough, this law was discovered   before the other three laws of  thermodynamics,  yet it is the most subtle among them.   So let us start the story of entropy with Sadi Carnot.

\medskip

                Nicolas L\'{e}onard Sadi Carnot (1796-1832)  was the eldest son of Lazare Carnot (1753-1823), a prominent French  mathematician, physicist, administrator and politician in various governments of the French Revolution.   Carnot the father was a member of the Directory during the French Revolution and was Napoleon's minister of the interior  during the Hundred Days in 1815. Sadi was named after the Persian poet, writer  and moralist  Saadi of Shiraz (1210-1291). It is said that the symbol  $S$ for entropy was chosen by Clausius in reference to Sadi Carnot's first initial.  Sadi Carnot was trained in the
 \'{E}cole Polytechnique, whose primary task was to train  engineers for the military and industry.  But among his professors were great theorists  such as Poisson, Amp\`ere, and Gay-Lussac.  Carnot died at the  age of 36 of cholera. 

\medskip 

Sadi Carnot,  like \'Evariste  Galois,  had a tragic ending and his genius  was not recognized  during his short life.  Their ideas were far ahead of their time and   the full appreciation of the depth of their  work came much  later. Carnot's `impossibility theorem' is to some extent similar to Galois's work on algebraic unsolvability  of general equations of degree bigger than or equal to five. Both proved their `impossibility theorems'  not directly, but indirectly by developing some obstructions. These obstructions were embodied by the {\it Galois group}  in the case of Galois and the {\it Carnot engine}  in the case of Carnot. 
Carnot is rightfully considered the father of thermodynamics as he  laid the foundation on which  Rudolf Clausius  formulated the second law of thermodynamics and based his  notion of entropy. So let us see how Carnot developed his theory of heat engines and was led to his main theorem.

\vskip 1cm

\begin{figure}[H]
\begin{center}
\includegraphics[scale=0.8]{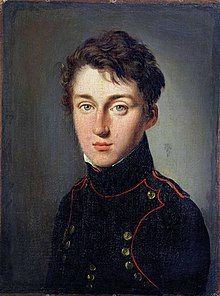}
\end{center}
\caption{
 Sadi Carnot in 1813 at the age of 17 in the traditional uniform of a student of the
   \'{E}cole Polytechnique in Paris. }
\end{figure}

            In 1824 the young    Sadi Carnot  wrote a  short  book  of about 118 pages entitled {\it R\'{e}flexions sur la puissance motrice du feu et sur les machines propres \`{a}  d\'{e}velopper cette puissance},\footnote{Reflections on the Motive Power of Fire and on Machines Fitted to Develop that Power, first published in French in Paris, 1824.}
in which he tried to explain his    general theory of steam engines and their efficiency, that is, the rate of conversion of thermal  energy to mechanical energy,   in the simplest possible terms with minimal reliance  on  mathematics.  The book was meant to be a popular account, but it attracted little attention at the time of its publication, and Carnot did not receive the recognition  that he deserved during his life.  Later on in the hands of \'Emile Clapeyron, William Thomson (later Lord Kelvin), and especially Rudolf   Clausius, Carnot's book   was recognized as a founding text of the science of thermodynamics.
Here  are  the opening lines  of Carnot's monograph:

       \begin{quotation}
       
     \noindent {\it ``Every one knows that heat can produce motion. That it possesses vast motive power no one can doubt, in
these days when the steam-engine is everywhere so well known.

\noindent To heat also are due the vast movements which take place on the earth. It causes the agitations of the atmosphere,
the ascension of clouds, the fall of rain and of meteors, the currents of water which channel the surface of the
globe, and of which man has thus far employed but a small portion. Even earthquakes and volcanic eruptions are
the result of heat.

\noindent From this immense reservoir we may draw the moving force necessary for our purposes. Nature, in providing us
with combustibles on all sides, has given us the power to produce, at all times and in all places, heat and the
impelling power which is the result of it. To develop this power, to appropriate it to our uses, is the object of heat-engines.

\noindent The study of these engines is of the greatest interest, their importance is enormous, their use is continually
increasing, and they seem destined to produce a great revolution in the civilized world.

\noindent [...]

\noindent The question has often been raised whether the motive power of heat  is unbounded, whether the possible
improvements in
steam-engines have an assignable limit,---a limit which the nature of things will not allow to be passed by any
means whatever; or whether, on the contrary, these improvements may be carried on indefinitely. We have long
sought, and are seeking to-day, to ascertain whether there are in existence agents preferable to the vapor of water
for developing the motive power of heat; whether atmospheric air, for example, would not present in this respect
great advantages. We propose now to submit these questions to a deliberate examination.''}\\
---Sadi Carnot
\end{quotation}

\vskip 1cm

\begin{figure}[H]
\begin{center}
\includegraphics[scale=0.5]{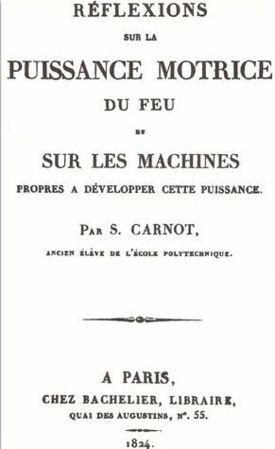}\\
\end{center}
\caption{Title page of the first  French edition of Sadi Carnot's Motive Power of Fire in 1824.}
\end{figure}

         Sadi Carnot exhibited remarkable insight  by formulating an abstract and theoretical model for a steam engine, which  is now  aptly named a  {\it Carnot engine}. What sets Carnot's accomplishment apart is his ability to construct this conceptual model independently of any specific operational details, establishing a framework that transcended the particulars of individual engines. In a parallel vein, this conceptual leap  should be compared with  the visionary thinking of Alan Turing, who, years later,  conceived the notion of an abstract computer encapsulated in what we now identify as a {\it Turing machine}. Both Carnot's engine and Turing's machine epitomize the power of abstraction, enabling the development of comprehensive theoretical frameworks that have far-reaching implications beyond their initial contexts.   
         
        \medskip    
               In his  book  Carnot  basically proved two  remarkable statements to the effect that: 
\begin{enumerate}
\item  There is an upper limit to the efficiency of steam engines. 
\item This  maximum efficiency only depends on the  temperatures of the heat source and the sink (condenser).  
\end{enumerate}

But he could not determine the exact value of this maximum efficiency:
 \begin{quotation}
            \noindent {\it ``The motive power of heat is independent of the agents employed to realize it; its quantity is fixed solely by the temperatures of the bodies between which is effected, finally, the transfer of the caloric.''}

   \noindent{\it ``In the fall of caloric the motive power undoubtedly increases with the difference of temperature between the warm and the cold bodies; but we do not know whether it is proportional to this difference.''} \\
---Sadi Carnot
 \end{quotation}

           Carnot's efficiency theorem and the related concepts of {\it reversibility,  Carnot engine and Carnot cycle}  are  the foundations  on  which Clausius introduced his entropy and the second law of thermodynamics.  What is all the more remarkable about Carnot's work is that he arrived at  a formulation of his principle    long before the first law of thermodynamics  and the true nature of heat  as thermal energy were  understood. He had to rely on the prevailing erroneous {\it caloric theory} of heat, according to which heat is a weightless substance  called {\it caloric} that cannot be created or destroyed, and as it goes from one body to another, the amount in each body increases or decreases.   Yet his genius guided him to a correct law of nature which eventually led to the second law of thermodynamics. Let us briefly explain this point.

\medskip 

A leitmotif in Carnot's work  was an analogy he  saw  between  the workings of steam engines and waterwheels. A waterwheel brings a certain amount of  water from a higher elevation   to a lower elevation  and produces a certain amount of work in between. This is the result of converting the potential energy of the water to the kinetic energy of the wheel. A steam engine takes a certain amount of heat at  a higher temperature and, after extracting work, discharges a certain quantity of heat at a  lower temperature. Thus Carnot made the analogy

\begin{center}
\begin{tabular}{ l c r }
  \text{Water} &$\longleftrightarrow$&  \text{Caloric} \\
  \text{Elevation} & $ \longleftrightarrow$ &\text{Temperature}  \\
  \end{tabular}
  \end{center}

\begin{figure}[H]
\begin{center}
\includegraphics[scale=0.9]{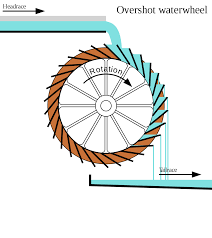}
\end{center}
\caption{A waterwheel can convert the  potential energy of water  into    the kinetic energy of the wheel and vice versa. An ideal waterwheel, without friction, is a reversible engine (Wikipedia). }
\end{figure}

\begin{quotation}
\noindent {\it ``The motive power of a waterfall depends on its height and on the
quantity of the liquid; the motive power of heat depends also on the
quantity of caloric used, and on what may be termed, [...] the \emph{height of its fall}, that is to say, the difference of temperature of the bodies between which the
exchange of caloric is made. In the waterfall the motive power is
exactly proportional to the difference of level between the higher and lower
reservoirs. In the fall of caloric the motive power undoubtedly
increases with the difference of temperature between the warm and the cold
bodies [...]." }\\
---Sadi Carnot
\end{quotation}

A waterwheel can work backward and lift  water if we turn the wheel and impart mechanical work to it. It turns kinetic energy into potential energy.  An ideal waterwheel, without friction, is a reversible engine.
Carnot conceived, and this is one of his most important contributions,  an ideal heat  engine that would work  in a similar  way without  wasting any energy due to friction  between parts, etc.  Such an   engine  works in a reversible manner  and is always in equilibrium. This is now called a  {\it Carnot engine}, which  goes  through a {\it Carnot cycle} repeatedly to extract  work from  heat.  A Carnot engine is a hypothetical engine that Carnot used  to make   {\it gedanken experiments}   and prove his theorem.

%\begin{center}
%\centering
%\includegraphics[scale=0.15]{Carnot.png}\\
%\smallskip 
%A Carnot engine
%end{center}

\medskip

A Carnot  engine takes an initial amount of heat $ Q_1$ at absolute temperature $ T_1$  and releases  some of it, say $ Q_2$ at  absolute temperature $ T_2$. The difference $W=  Q_1- Q_2$ is turned into mechanical energy. Now the question is: why can heat not be converted entirely into mechanical energy?
 That is,  why can we never have $W=Q_1$? Carnot showed, by coupling an engine to a reversed one, that no engine working between the same temperatures yields more work than a reversible one, or else perpetual motion would follow; in today's terms, the coupled engines would draw work from a single body. An engine with $W=Q_1$, coupled to a reversed Carnot cycle that returns $Q_1$ to the hot body, would do just that. 
The efficiency of the engine is then  $\frac{ Q_1- Q_2}{ Q_1}$.
Carnot argued, based on the non-existence of perpetual motion machines, that the efficiency of his reversible heat engine  is independent of the nature of the working substance and the practical arrangements of the engine. This maximum efficiency was later shown by Thomson and Clausius to be equal  to $\frac{ T_1- T_2}{ T_1}$, so that
$$  \frac{ Q_1- Q_2}{ Q_1} =\frac{ T_1- T_2}{ T_1},$$
from which we have
\begin{equation}  \label{Carnot1}\frac{ Q_1}{ T_1} = \frac{ Q_2}{ T_2}.
\end{equation}
In fact this equation only concerns the absolute values and it  is crucial to introduce a sign in front of $Q$ governing the direction of the exchange of heat between the system and its surroundings. This sign is positive for the heat given to the system. Then the above equation becomes, for a reversible Carnot cycle, the fact that the sum of the reduced (\ie divided by absolute temperature) heat quantities furnished to the system is zero. Passing to the limit, for an arbitrary reversible cycle, one obtains the fundamental equation
\begin{equation}  \label{Carnot1bis}\oint \frac{ \delta Q_{\rm rev}}{ T} =0, 
\end{equation}
which characterizes the inverse $\frac{1}{T}$ of the absolute temperature as an integrating  factor for the differential form $\delta Q_{\rm rev}$.  

\medskip 

Note that we  have already encountered the abstract existence of such an integrating factor in our earlier discussion of Gauss’s proof of the existence of isothermal coordinates in Section \ref{Gausss}. There, the integrating factor emerged naturally as the key ingredient that allowed Gauss to transform a given metric locally into one conformally equivalent to the Euclidean metric. Its role was precisely to guarantee the possibility of introducing new coordinates in which the metric takes the particularly simple ``isothermal” form, thereby linking the geometry of surfaces to the analytic theory of partial differential equations.

\section{Thermodynamics comes of age}

But real  heat engines are quite wasteful: for the same heat $Q_1$ taken in, a real engine working at the same temperatures rejects more heat than an ideal Carnot engine, so that the work $W $ it does is less than the work done by the Carnot engine.  Thus the efficiency of a real  heat engine working between temperatures $ T_1$ and $ T_2$ is always less than the efficiency of a Carnot engine working between the same temperatures.  That is,
$$ \frac{ Q_1- Q_2}{ Q_1}\leq \frac{ Q_1^{\rm rev}- Q_2^{\rm rev}}{ Q_1^{\rm rev}} = \frac{ T_1- T_2}{ T_1}.$$
And hence, for an engine working between the temperatures $T_1$ and $T_2$,
\begin{equation} \label{Carnot2}
\frac{ Q_1}{ T_1} - \frac{ Q_2}{ T_2} \leq 0.
  \end{equation}

\medskip

The prevailing theory of heat at the time of Carnot was that heat is the measure of a conserved substance, called {\it caloric},   that moves from hotter to colder bodies. This was accepted by Carnot.  In his waterwheel analogy caloric  would correspond  to water which, when falling from higher to lower elevation,   produces mechanical work.   But the caloric theory was challenged by Benjamin Thompson's (Count Rumford) cannon-boring experiments in 1798 in Munich, which would indicate that heat is a kind of motion or mechanical energy. But Rumford did not quantify the mechanical equivalent of heat. 

\medskip

The long debate and controversy on the nature of heat finally came to an end in the middle  of  the 19th century when it was experimentally confirmed  by Julius Robert von Mayer (1814-1878) and  James Prescott Joule (1818-1889)  that the caloric theory of heat is  wrong and heat is a form of mechanical energy. In particular heat is not a substance that flows from hot to cold bodies. In Joule's  words: {\it  ``Wherever mechanical force is expended, an exact equivalent of heat is always obtained.''} This is the first law of thermodynamics. Mayer was a German physician, chemist, and physicist, and Joule was  an English physicist   and 
brewer.  The value of the {\it mechanical equivalent of heat} determined by Joule\endnote{The actual value   determined by Joule was 
4.155 $\text{J\,cal}^{-1}.$}  was  close to its currently accepted value,  which is 
$$ \text{ 1  calorie  = 4.186  joules.}$$

\medskip 

Mathematically,  the difference between the caloric theory of heat and its  mechanical  theory is the difference between  an exact 1-form and a differential 1-form.  Let us explain this. The heat exchange in a body that goes through a thermodynamic process  between states $A$  and $B$   is calculated as a line integral 
$$\Delta Q= \int_A^B \delta Q,$$ where $\delta Q,$  the infinitesimal heat exchange, is a differential 1-form.  The caloric theory would imply  that there is a state function $Q$ such that $\delta Q= dQ.$ That is, $\delta Q$ is an  exact differential.  In that case the heat exchange would be equal to $Q(B)-Q(A),$ independent of the path taken by the system. But it was eventually understood that this is not the case.  Work, like heat,  is not a state function  either,  and is measured by the line integral of a 1-form $\delta W$. The internal energy, $U$,  however,  is a state function and hence  the change in internal energy of a system is independent of the path taken by the system. 
Now the first law of thermodynamics, as formulated by Kelvin and Clausius,  can be expressed as
$$dU  = \delta Q - \delta W, $$
where $\delta W$ is the work done by the system.

  Clausius used   Carnot's theorem on the maximum efficiency of heat engines and Carnot cycles  to define the entropy and derive the second  law of thermodynamics as follows. Consider the expression  $\frac{\delta Q}{T}$. In modern language it is a 1-form. By decomposing a reversible cycle in the P-V plane\endnote{The choice of the P-V plane is not limited to ideal gases. By the state postulate, any simple compressible system requires two independent coordinates to define its state. The Gibbs phase rule shows that, while pressure and temperature become dependent variables during a phase change (e.g., boiling water), pressure and volume remain independent. Thus, the area under the curve in a P-V diagram remains a valid representation of mechanical work ($W = \int P dV$) even for complex two-phase fluids like the steam in the steam engines of Carnot's time.} into small Carnot cycles and using \eqref{Carnot1}, Clausius showed that for any two points $A$ and $B$  and any reversible paths between them
$$ \int_A^B \frac{\delta Q}{T}$$
is path independent and thus depends only on $A$ and $B$. It follows that there is a state function $S$ such that
$$ \int_A^B \frac{\delta Q}{T} = S_B -S_A.$$  

In the case of a real engine,  the efficiency is less than the maximum  and we should  use the relation \eqref{Carnot2}.  By a similar argument, \eqref{Carnot2} extends to any cycle, as \eqref{Carnot1bis} extends \eqref{Carnot1}:  for a not necessarily reversible engine
\begin{equation} \oint \frac{\delta Q}{T} \leq 0, \label{2ndLaw}
\end{equation}
with equality only for reversible cycles.
This inequality expresses the lower efficiency of an irreversible engine.

It was in this context that Rudolf Clausius  introduced the notion of {\it entropy}  in a series of nine  papers  between  1850  and 1865.  In Clausius's formulation the entropy $S$ of a system is defined, for reversible exchanges of heat, by the equation
\begin{equation} dS= \frac{\delta Q}{T},  \label{ClausEnt}
\end{equation}
where $\delta Q$ is a  differential 1-form  whose line integral along a curve gives the total amount of heat received by the system. This 1-form is not exact in general and so the inverse temperature $\frac{1}{T}$ appears as the {\it integrating factor} for this 1-form.  Moreover, equation 
\eqref{2ndLaw} shows that in an irreversible  cyclic process
$$ \oint  \frac{\delta Q}{T} <0,$$
while $\oint dS = 0$ since $S$ is a state function.

\medskip 

The non-exactness of the heat 1-form $\delta Q$  and the existence of an integrating factor were  used by Carath\'eodory in 1909  to give a  geometric approach to thermodynamics  and entropy, of which we shall  not say anything in this book.\endnote{Carath\'eodory, Constantin. {\it Untersuchungen über die Grundlagen der Thermodynamik.} Mathematische Annalen, 67 (1909), 355-386. }

\vskip 1cm

\begin{figure}[H]
\begin{center}
\includegraphics[scale=1]{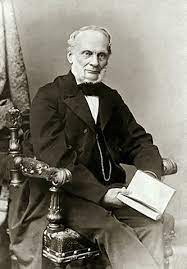}\\
\end{center}
\caption{Rudolf Clausius}
\end{figure}

 Rudolf Clausius summarized the first and second laws of thermodynamics at the end of his seminal 1865 memoir on the mechanical theory of heat in an elegant  way:\footnote{Clausius, R. (1865), ``Ueber verschiedene für die Anwendung bequeme Formen der Hauptgleichungen der mechanischen Wärmetheorie", Annalen der Physik und Chemie, 125 (7): 353-400. Translation from R. Clausius, The Mechanical Theory of Heat, ed. T. Archer Hirst, John van Voorst, London, 1867, p. 365.}
\begin{quote}
{\it ``For the present I will confine myself to the statement of one result. If for the entire universe we conceive the same magnitude to be determined, consistently and with due regard to all circumstances, which for a single body I have called entropy, and if at the same time we introduce the other and simpler conception of energy, we may express in the following manner the fundamental laws of the universe which correspond to the two fundamental theorems of the mechanical theory of heat.}
\begin{enumerate}
\item {\it The energy of the universe is constant.}
\item {\it The entropy of the universe tends to a maximum."}
\end{enumerate}
\end{quote}

 \medskip 

In 1867, James Clerk Maxwell proposed a thought experiment that challenged the foundations of the \textit{second  law of thermodynamics}. The hypothetical creature in this experiment, later dubbed ``Maxwell's demon," was designed to show a way to violate the law that entropy always increases in an isolated system. In his own words, as printed in his {\it Theory of Heat} (1871):
\begin{quote}
{\it ``... if we conceive a being whose faculties are so sharpened that he can follow every molecule in its course, such a being, whose attributes are still as essentially finite as our own, would be able to do what is at present impossible to us. For we have seen that the molecules in a vessel full of air at uniform temperature are moving with velocities by no means uniform, though the mean velocity of any great number of them, arbitrarily selected, is almost exactly uniform. Now let us suppose that such a vessel is divided into two portions, A and B, by a division in which there is a small hole, and that a being, who can see the individual molecules, opens and closes this hole, so as to allow only the swifter molecules to pass from A to B, and only the slower ones to pass from B to A. He will thus, without expenditure of work, raise the temperature of B and lower that of A, in contradiction to the second law of thermodynamics."}\\
---James Clerk Maxwell\endnote{J.C. Maxwell, Theory of Heat, London, 1871, pp. 308-309.}
\end{quote}

Thus Maxwell's thought experiment involved a container of gas with molecules moving at different speeds, separated into two chambers by a partition. The demon operates a small door between the two chambers. By selectively opening and closing the door, the demon allows faster (hotter) molecules to pass into one chamber and slower (colder) molecules into the other. Over time, one chamber becomes hotter and the other colder, effectively reducing the overall entropy of the system without doing any work.
This process seems to contradict the \textit{second law of thermodynamics}, which states that in any isolated system, entropy (a measure of disorder) must either stay constant or increase. Maxwell's demon appears to reverse the increase of entropy, creating a more ordered system (with one side hotter and the other colder) without any expenditure of energy!\endnote{In the \textit{Meditationes de Prima Philosophia} (1641), Ren\'e Descartes introduces the famous \emph{genius malignus}, a hypothetical ``evil demon'' capable of deceiving him about everything he believes, from sensory experience to mathematical truth. Unlike earlier religious images of demons, Descartes' figure is a philosophical instrument: by imagining a perfectly powerful deceiver, he pushes doubt to its extreme limit so that only genuinely indubitable knowledge, ultimately the \emph{cogito}, survives. This use of a hypothetical intelligence to probe the limits of certainty forms the beginning of a long intellectual lineage in which ``demons'' serve as conceptual stress tests rather than supernatural beings. In later centuries, the role of Descartes' epistemic adversary is echoed in the hyper-rational Laplacean demon, who knows all initial conditions and predicts the universe with perfect determinism, and in Maxwell's thermodynamic demon, who teases apart the foundations of entropy by manipulating microscopic information. From philosophy to physics, the demon persists as a boundary figure: what appears first as a threat to knowledge becomes, over time, a tool for exposing the limits of prediction, computation, and the laws of nature.}

\medskip 

Over the years, scientists have offered various solutions to resolve the paradox presented by Maxwell's demon. These responses rely on deeper understandings of information theory, quantum mechanics, and the physical processes behind measurement and computation.
In 1929, Leo Szilard proposed that the demon’s actions involve the acquisition of information about the molecules’ velocities, connecting the paradox to \textit{information theory}. Szilard argued that while the demon could theoretically sort molecules and decrease the entropy of the gas, it must gather information about each molecule’s speed. In Szilard's view, this act of measurement necessarily produces entropy, compensating for the decrease in the gas.
Szilard's insight laid the groundwork for later developments in the \textit{thermodynamics of information}. In 1982, Charles Bennett showed that a measurement can be made reversibly, at no entropy cost, and that the unavoidable cost lies instead in the demon's need to ``forget" information (reset its memory) before the next measurement, a cost that Landauer's principle, described next, makes precise; this maintains the validity of the second law of thermodynamics.

\medskip

In 1961, Rolf Landauer further developed the connection between information and thermodynamics. According to \textit{Landauer’s principle}, erasing information from a memory storage device requires a minimum amount of energy. Specifically, the erasure of one bit of information dissipates at least $kT\log 2$ of heat into surroundings at temperature $T$, whose entropy grows by at least $k\log 2$, where $k$ is Boltzmann’s constant.
Applied to Maxwell’s demon, this principle implies that while the demon can perform its task, it must eventually reset its memory to continue sorting molecules. The process of resetting the demon’s memory requires work and increases entropy, thus compensating for the apparent decrease in entropy caused by sorting the molecules.
More recent studies have explored Maxwell’s demon in the context of \textit{quantum mechanics}. In quantum systems, measurement itself can alter the state of the system, adding  further  complexity to the demon’s role. Quantum measurement introduces an inherent uncertainty, meaning that the demon cannot obtain perfect information about a state it does not know without disturbing the system.
Moreover, the demon’s interference with the quantum system leads to the creation of entanglement between the demon and the system, effectively preventing the demon from fully reversing the entropy increase. This adds another layer of protection to the second law of thermodynamics in the quantum domain.

\medskip 

Maxwell’s demon posed a significant conceptual challenge to the second law of thermodynamics, but various responses have shown that the demon cannot circumvent the law. Whether through the thermodynamic cost that Szilard placed in measurement and that Bennett, after Landauer, placed in memory erasure, or through the uncertainty and entanglement inherent in quantum mechanics, the second law remains intact. In any case, Maxwell’s thought experiment has, in fact, deepened our understanding of the relationship between \textit{information} and \textit{entropy}, leading to important developments in both thermodynamics and information theory,  to be followed later in this chapter.

\begin{figure}[H]
\begin{center}
\includegraphics[scale=0.6]{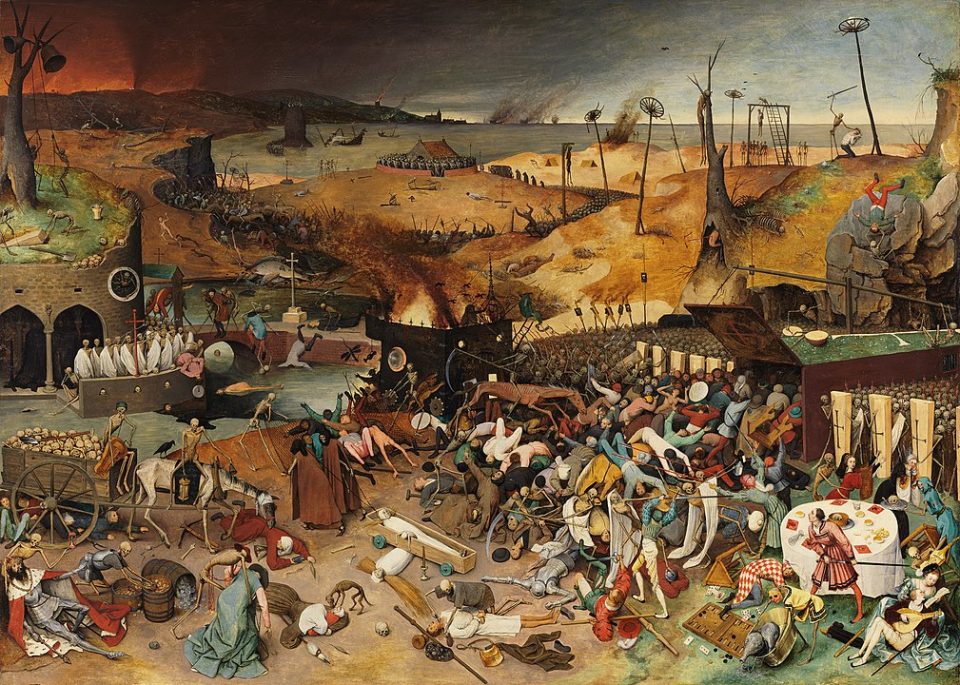}\\
\end{center}
\caption{Pieter Bruegel the Elder (ca. 1525-1569), The Triumph of Death, ca. 1562. Museo del Prado, Madrid.}
\end{figure}

    \vskip 1cm

\section{The kinetic theory of gases}

\begin{quote}
{\it ``Krönig assumes that the molecules of gas do not oscillate about
definite positions of equilibrium, but that they move with constant velocity
in right lines until they strike against other molecules, or against some
surface which to them is impermeable. I share this view completely, and I also
believe that the expansive force of the gas arises from this motion. On the
other hand, I am of opinion that this is not the only motion present. [...] it
may be proved that the \emph{vis viva} of the translatory motion alone is too
small to represent the whole heat present in the gas.''}\\
---Rudolf Clausius, 1857\footnote{R. Clausius, {\it On the nature of the motion which we call heat}, Philosophical Magazine 14 (1857), 108-127, section 2. Originally published in German as {\it Über die Art der Bewegung, welche wir Wärme nennen}, Annalen der Physik 100 (1857), 353-380.}

\end{quote}

With the work of Clausius, Joule, Thomson,   and others,  the science of thermodynamics reached a mature state by the 1860s. But thermodynamics  is after all only a phenomenological theory that  describes macroscopic systems at equilibrium.  Thus, it was immediately  felt that  the laws of thermodynamics and the definition of entropy should be derived   from a more fundamental theory, i.e.,  a microscopic theory   that would rely on nothing  but Newton's laws of classical mechanics applied to (as yet hypothetical) atoms and molecules.  As Maxwell put it:

\begin{quotation}
\noindent {\it ``The second law must either be founded on our actual experience in dealing with real bodies of sensible magnitude, or else deduced from the molecular theory of these bodies, on the hypothesis that the behaviour of bodies consisting of millions of molecules may be deduced from the theory of the encounters of pairs of molecules, by supposing the relative frequency of different kinds of encounters to be distributed according to the laws of probability. The truth of the second law is therefore a statistical, not a mathematical, truth, for it depends on the fact that the bodies we deal with consist of millions of molecules, and that we never can get hold of single molecules.''}\endnote{Maxwell, J. C. (1878),  {\it Tait’s thermodynamics.} Nature 17: 257–9, 278–80, quoted in ``James Clerk Maxwell: Perspectives on his life and work," Raymond Flood (Editor), Mark McCartney (Editor), Andrew Whitaker (Editor).}

\end{quotation}

What made such a derivation plausible  was the {\it atomic hypothesis},  according to which atoms are  basic building blocks  of everything including the macroscopic systems  that form the subject of thermodynamics. But even if one believed   in atoms, whose existence,  in view of  the lack of any direct experimental evidence,   was still in doubt in the 19th century,  it would still be practically impossible  to derive the laws of thermodynamics in a straightforward manner following the laws of classical mechanics. For example,  a mole of oxygen O$_2$ has a mass of 32 grams and   contains $6 \cdot 10^{23}$ oxygen molecules. Treated as a point, each molecule needs 6 phase-space coordinates to specify its position and velocity, and hence overall we have $36 \cdot 10^{23}$ coordinates
to compute! No computer, even today,  can solve the resulting Newton's equations even if we have perfect knowledge of initial conditions and forces that are involved. But in reality, and this was yet another major puzzle, a macroscopic system in equilibrium can be completely described by just a few parameters. For example  the   state of a gas in equilibrium is completely   determined by any  2  of the  3 parameters,  $(P, T, V),$ its pressure, temperature, and volume. How can this big reduction   be understood from just classical
mechanics?

\medskip

The solution of both puzzles came in the form of two separate but interrelated theories,  the {\it kinetic theory of gases}  of Clausius, James Clerk Maxwell (1831-1879) and especially Ludwig Boltzmann (1844-1906), and the {\it statistical mechanics} of Boltzmann and Josiah Willard Gibbs (1839-1903). 
In both theories instead  of describing the state of a system by  the positions and momenta of all constituent particles,  the state  is represented by a  {\it probability density  function}. In the case of kinetic theory, it is a density \( f= f(\mathbf{r}, \mathbf{v}, t) \) on the phase space of a single particle, and  $f$ would give the density of the number of atoms in a small volume  around  the point $({\bf r}, \mathbf{v})$  at  time $t$. In the case of Gibbs's statistical mechanics, the density lives on the phase space of the whole system, and there is no time dependence since it deals mostly with systems in {\it  equilibrium}. This  is how statistical ideas and probability theory entered into physics. In kinetic theory, instead of finding the trajectory of a point in a phase  space with millions and millions of coordinates, one finds the evolution of a  density function  on  the  much smaller  phase  space of a single   particle! Moreover,  treating quantities like energy as random variables  enables one to study their {\it fluctuations}, while in thermodynamics one only has access to  {\it expectation  values} of them. 

\medskip

In his 1857 paper {\it Über die Art der Bewegung, welche wir Wärme nennen} ({\it On the nature of the motion we call heat}), building on ideas of Daniel Bernoulli, Clausius modeled gases as large collections of molecules moving in all directions with various speeds, colliding elastically with each other and with the walls of the container. He derived the mean-square molecular speed in terms of macroscopic thermodynamic quantities such as pressure, volume, and temperature, establishing a bridge between microscopic dynamics and macroscopic observables. This work, together with his 1858 paper which introduced the mean free path, paved the way for statistical mechanics as later developed by Maxwell and Boltzmann.
In the 1857 paper Clausius also computed the root-mean-square speed of molecules in a gas,  and for oxygen gave the value of  461 meters per second at  the temperature of melting  ice,  
which  is very close to its  current value.

\medskip 
The pioneering contributions of Clausius and Maxwell to the kinetic theory of gases laid the foundation for Ludwig Boltzmann’s monumental work in statistical mechanics. As we saw above, Clausius introduced the key idea of relating macroscopic thermodynamic quantities, such as pressure and temperature, to the microscopic motions of molecules, while Maxwell developed the statistical framework, most notably through his celebrated velocity distribution law. Building on these insights, Boltzmann transformed kinetic theory into a comprehensive theory of statistical mechanics, formulating the Boltzmann equation and the celebrated H-theorem, and establishing a deep connection between entropy, probability, and the second law of thermodynamics. His work not only unified the microscopic and macroscopic descriptions of nature but also profoundly influenced the development of modern physics, from thermodynamics to quantum theory.

\medskip 

The \emph{Boltzmann equation} is a fundamental kinetic equation describing the time evolution of the \emph{one-particle distribution function}
\[
f(\mathbf{r},\mathbf{v},t) \ge 0,
\]
which gives the density of particles in phase space at position $\mathbf{r} \in \mathbb{R}^3$, velocity $\mathbf{v} \in \mathbb{R}^3$, and time $t$. 
For a dilute gas of identical particles of mass $m$ interacting via short-range elastic collisions, the equation reads
\[
\frac{\partial f}{\partial t} + \mathbf{v} \cdot \nabla_{\mathbf{r}} f 
+ \frac{\mathbf{F}}{m} \cdot \nabla_{\mathbf{v}} f 
= Q(f,f),
\]
where $\mathbf{F}$ is an external force per particle and $Q(f,f)$ is the \emph{collision term},  whose exact definition we do not need to discuss here. 
Suffice it to say that the collision term  counts how collisions change the number of particles moving with a given velocity. It has two parts:
a gain term for particles scattered into that velocity by collisions, and 
a loss term for particles scattered out of that velocity into other velocities.
It’s essentially the ``accounting” of how particle velocities are shuffled around by collisions.
Collisions conserve mass, momentum, and energy: the collision term satisfies
\[
\int \varphi\, Q(f,f)\, d\mathbf{v} = 0 \quad \text{for } \varphi = m,\ m\mathbf{v},\ \frac12 m|\mathbf{v}|^2.
\]

\medskip 

Boltzmann introduced the \emph{H-function}
\begin{equation}
H(t) = \int_{\mathbb{R}^3} \int_{\mathbb{R}^3} f \log f \, d\mathbf{v} \, d\mathbf{r}, \label{BEntropy3}
\end{equation}
and showed
that, for a spatially homogeneous gas (or a gas in a container at equilibrium),
\[
\frac{dH}{dt} \le 0,
\]
with equality if and only if $f$ is a \emph{Maxwell-Boltzmann equilibrium}
\[
f_{\mathrm{eq}}(\mathbf{v}) = A \exp\!\left( - \frac{m|\mathbf{v}-\mathbf{u}|^2}{2kT} \right).
\]
This is the \emph{H-theorem}, expressing the tendency toward thermodynamic equilibrium.

\medskip

As we saw in the last section, the  second law of thermodynamics, as formulated by Clausius,  states that the entropy of an isolated system never decreases. This was derived by macroscopic (i.e., thermodynamical) arguments. The H-theorem provides a microscopic explanation for this law, where the entropy \( S \) of a system is related to the H-function by:
\begin{equation} 
S = -k H. \label{Hentropy}
\end{equation}
As \( H(t) \) decreases over time, the entropy \( S \) increases, in accordance with the second law of thermodynamics. At equilibrium, the system reaches a state of maximum entropy, where no further entropy production occurs.
Thus, the H-theorem offers a statistical derivation of the second law, showing how molecular collisions drive the system toward thermodynamic equilibrium, where the entropy is maximized.

\medskip

The Boltzmann equation and the H-theorem form the foundation of kinetic theory, providing a statistical description of gases and a microscopic derivation of the laws of thermodynamics. The H-theorem explains the irreversibility of natural processes and the increase of entropy, as described by the second law of thermodynamics. Together, these results offer deep insights into the relationship between microscopic particle dynamics and macroscopic thermodynamic behavior.

\section{The energy-entropy competition}
\begin{quote}
\noindent {\it ``Ludwig Boltzmann, who spent much of his life studying statistical mechanics, died in
1906, by his own hand. Paul Ehrenfest, carrying on the work, died similarly in 1933. Now it is our turn to study statistical mechanics.''}\footnote{David
Goodstein, ``States of Matter.''}
\end{quote}

\begin{figure}[H]
\begin{center}
\includegraphics[scale=0.9]{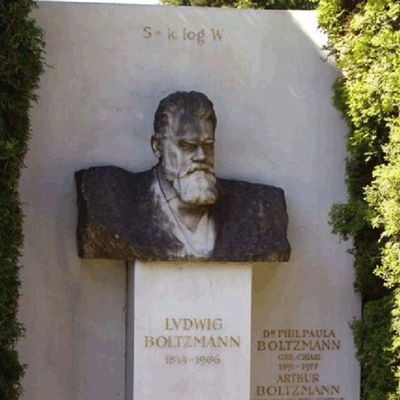}
\end{center}
\caption{The entropy formula $S= k\log W$ carved  on Ludwig Boltzmann's gravestone in  the Vienna Zentralfriedhof (Central Cemetery).\label{Boltzmann} }
\end{figure}

One naturally wonders where the Boltzmann   definition of  entropy via the relation \eqref{BEntropy3}   came from, and  why   it  is related to Clausius's entropy \eqref{ClausEnt}. After all \eqref{BEntropy3} looks so different from \eqref{ClausEnt}!  How was Boltzmann  guided to his entropy  in his kinetic theory of gases? Answering this question leads us to yet another  definition  of  entropy, a more fundamental  definition, and perhaps the most fundamental of all. This is the relation  that adorns 
Boltzmann's  gravestone in  his resting place in Zentralfriedhof cemetery  in Vienna, Austria (Figure \ref{Boltzmann}).  It defines the  entropy $S$ of a {\it macrostate}  as 
 \begin{equation} S= k  \log W, \label{BoltzGrave}
\end{equation}
where   $k$ is Boltzmann's constant which is equal  to $1.380649 \times  10^{-23}$  J/K, and $W$, for the German word {\it Wahrscheinlichkeit} (probability),   is the total number of {\it microstates}  that correspond to the given {\it macrostate.}\endnote{
This equation was most probably written in this form first by Max Planck and it does not appear explicitly in this form in Boltzmann's writings.  Planck  attributes the idea of the equation to Boltzmann's work. The formula, in the form Planck gave it, was carved on Boltzmann's monument, unveiled in 1933. }

\medskip 

Boltzmann arrived at his definition of entropy by discretizing the mechanical phase space into cells according to energy levels. To give a simple  example, 
  imagine we have a system in thermal equilibrium with a heat bath at inverse temperature  $\beta = \frac{1}{kT}$. Let us assume  that the system  has $N$ microstates, of which $N_1$ have energy $E_1$ and $N_2$ have energy $E_2$, with $E_1 < E_2$ and $N= N_1 + N_2$. The two energy levels define two macrostates.   Boltzmann argued that\endnote{
In statistical mechanics, a system in thermal equilibrium is described by the \textit{canonical ensemble}, where the probability \( P(E) \) of a system being in a particular state with energy \( E \) is given by the \textit{Boltzmann factor}:
\[
P(E) = \frac{e^{-\beta E}}{Z},
\]
where \( \beta = \frac{1}{k T} \) is the inverse temperature, and \( Z \) is the \textit{partition function}, defined as:
\[
Z = \sum_i e^{-\beta E_i},
\]
or, for continuous energies:
\[
Z = \int g(E)\, e^{-\beta E} \, dE,
\]
where \( g(E) \) is the density of states.}  each macrostate  has probability   
$$  p_i  =  \frac{N_i}{Z} e^{-\beta E_i}, \quad i=1, 2,$$ where $Z$, {\it the partition function},  is given by 
$$ Z= N_1 e^{-\beta E_1} + N_2 e^{-\beta E_2}.$$
Now we ask the question, which macrostate is more probable? We will see that answering this question will lead us to the  important concepts of {\it Boltzmann entropy}  and {\it (Helmholtz) free energy}. In fact  a simple calculation shows that the more probable macrostate is the state 
with  smaller {\it free energy}  as defined by 
$$F_i =  E_i - k T \log N_i, \quad i=1, 2. $$ 
Note that if $N_1= N_2 =1$ then the most  probable  state is simply the state with least energy. The free energy  embodies  the  competition between entropy as the logarithm of the volume of a macrostate, $\log N_i$,   and energy. At low temperatures the tendency of the system is to minimize the energy, but at  high temperatures it is the entropy that tends to maximize itself for the system to reach equilibrium. 
The quantity 
$$S_i= k\log N_i,$$ 
the logarithm of the number of microstates that define a macrostate,  was called  by Boltzmann  the entropy of the state, so that $F_i=E_i-TS_i$.

\medskip 

Motivated by the above formula for the free energy of a macrostate, we  define the {\it ensemble  free energy}  as 
\[
F=\langle E\rangle-TS,
\]
where $ \langle E\rangle$ is the average energy of the system and $S$ is the entropy defined by  
$$ \langle E\rangle = \sum_\sigma P(\sigma) E(\sigma), \quad \quad S = -k \sum_\sigma P(\sigma) \log P(\sigma),$$
the sums running over the $N$ microstates $\sigma$, each of energy $E(\sigma)$ and probability $P(\sigma)=e^{-\beta E(\sigma)}/Z$, as in the canonical ensemble.
A simple calculation then shows that 
\[
F =-k T\log Z.
\]

\medskip 
For another example, let us  consider a large number $N$ of {\it distinguishable}  particles that can occupy $m$ boxes  and let $N_i$ be the occupation number for  the box  $i$, so that $N= N_1+N_2 +\dots + N_m$. In this case the set of numbers $N_1, N_2, \dots, N_m$ is a {\it macrostate}  and a simple counting argument shows that the total 
number of possibilities, i.e., the number of {\it microstates} that correspond to the given macrostate,   is  given by the multinomial coefficient 
\[
W =  \binom{N}{N_1, N_2, \dots, N_m} = \frac{N!}{N_1! \, N_2! \, \dots \, N_m!}.
\]
If we assume $\frac{N_i}{N}\to p_i$ as $N$ tends to infinity, then we can use Stirling's approximation for 
factorials   to deduce that  as $N \to \infty$, 
$$  \frac{1}{N} \log W \to   S,$$
where 
\begin{equation}  S =  -  \sum_{i=1}^m p_i \log  p_i. \label{Ent2}
\end{equation}
We see that, up to the  physical factor  $k$,  the Boltzmann entropy \eqref{BoltzGrave} (per  particle) of a macrostate  defined  by the probability distribution   $p_i,   \, i=1, \dots, m, $ converges to the quantity $S$  defined by  \eqref{Ent2}.  For this reason $S$ is called the entropy of the probability distribution $\{p_i\}$.

\medskip

In his seminal 1948 article, Claude Shannon arrived at the same formula \eqref{Ent2} from a different perspective.  For Shannon,   entropy   is  a measure of {\it information content} of a discrete  probability distribution $p_1, \dots, p_m$ and as such is relevant for {\it data compression}  in communication channels. Let us recall his line of reasoning, although the mathematics is quite similar to what we discussed above.     Assume we are sending messages that are words of length $N$ formed from two letters, 
$a$ and $b$,
 like
$$ baaaabb,  \, \text{etc.}$$
There are $2^N$ such words and  if we {\it did not know} more about our alphabet, every word would be equally likely and all $N$ slots would be necessary to send our  messages.  Now assume we {\it know}  that  the letter $a$  comes  with probability $p$ and the letter $b$ with probability  $1-p$. Then  a `typical message' would have nearly 
$pN$  occurrences of the letter $a$ and $(1-p)N$ occurrences of the letter $b$.
 Thus  the total number of typical messages  
would be   given by the binomial coefficient
$$ W = {N \choose pN}  = \frac{N!}{(pN)! ((1-p)N)!}.$$
Using Stirling’s approximation for  $N!$  for large \( N \),  we  get
$$   \log_2 {W}= N S + O( \log_2  (N)),  $$
where
$$ S= -p \log_2 p -(1-p) \log_2 (1-p).$$

  \begin{figure}[H]
\begin{center}
\includegraphics[scale=0.5]{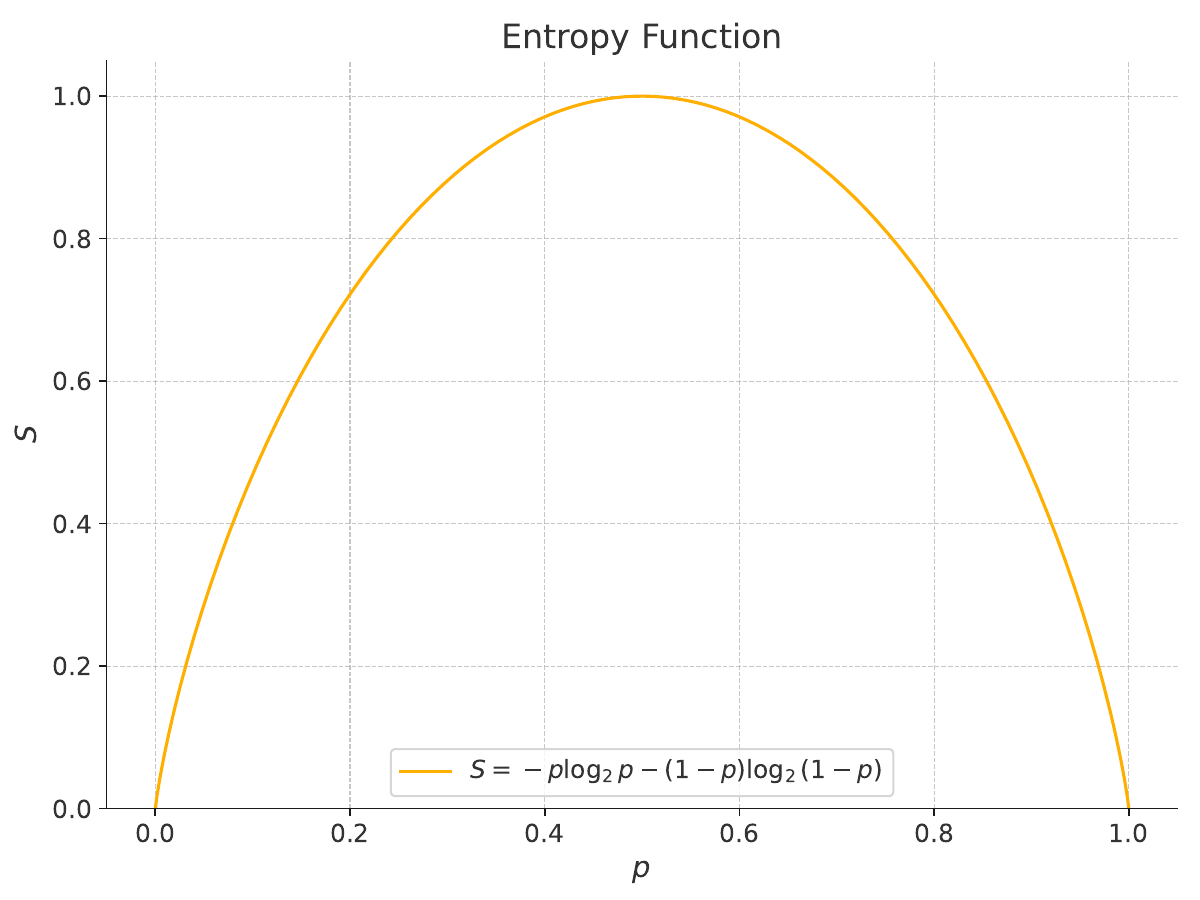}
\end{center}
\caption{The entropy  $S$ as a function of the probability $p.$ }
\end{figure}

If, instead of two,   we have $n$ letters, we obtain 
$$ S = -\sum_{i=1}^n p_i \log_2 p_i.$$
We see that, for two letters,   messages can be compressed to a shorter size of $NS\leq N$ bits. Thus one way to think of   Shannon's entropy is that it basically measures how much our data can be compressed in a communication channel. The least compression, which is in fact no compression at all, happens when all words are equally probable, and this corresponds to the maximum possible entropy, which is $S=1$ for two letters. The maximum  compression occurs when  all messages consist of one  letter only and this  corresponds to  minimum entropy $S=0$. 

\medskip

Now let us briefly review  the notions of {\it joint entropy, conditional entropy}, and {\it mutual information}. These measures quantify the uncertainty and dependence between random variables and are fundamental in communication and  data compression.  For simplicity we assume our random variables are discrete and finite. 
The \textit{joint entropy} of two random variables \( X \) and \( Y \), denoted \( S (X, Y) \), measures the uncertainty in both variables considered together. It is defined as:
\[
S(X, Y) = - \sum_{x \in X} \sum_{y \in Y} p(x, y) \log_2 p(x, y),
\]
where \( p(x, y) \) is the joint probability of \( X = x \) and \( Y = y \).
Joint entropy quantifies the uncertainty associated with the outcomes of both \( X \) and \( Y \). If \( X \) and \( Y \) are independent, then their joint entropy is simply the sum of their individual entropies:
\begin{equation}
S(X, Y) = S(X) + S(Y). \label{entadd}
\end{equation}
However, if \( X \) and \( Y \) are dependent, the joint entropy will be less than the sum of their entropies, reflecting the reduced uncertainty due to the dependence between the variables.

\medskip 

The \textit{conditional entropy} \( S(X|Y) \) measures the uncertainty in \( X \) given that we know the outcome of \( Y \). It is defined as:
\[
S (X|Y) = - \sum_{y \in Y} p(y) \sum_{x \in X} p(x|y) \log_2 p(x|y),
\]
where \( p(x|y) \) is the conditional probability of \( X = x \) given \( Y = y \), and \( p(y) \) is the marginal probability of \( Y = y \).
Conditional entropy quantifies the remaining uncertainty about \( X \) once we know the outcome of \( Y \). It satisfies the following relationship with the joint entropy:
\[
S(X|Y) = S(X, Y) - S(Y),
\]
which states that the conditional entropy is the difference between the joint entropy and the entropy of \( Y \).
If \( X \) and \( Y \) are independent, then \( S(X|Y) = S(X) \). If \( Y \) completely determines \( X \), then \( S (X|Y) = 0 \).

\medskip 

The \textit{mutual information} \( I(X; Y) \) quantifies the amount of information that one random variable contains about another. It measures the reduction in uncertainty of one random variable due to knowledge of the other. Mutual information is defined as:
\[
I(X; Y) = S(X) - S(X|Y),
\]
or equivalently:
\[
I(X; Y) = S (Y) - S (Y|X),
\]
or in terms of joint entropy:
\[
I(X; Y) = S(X) + S (Y) - S(X, Y).
\]
Mutual  information is always non-negative and symmetric, meaning that \( I(X; Y) = I(Y; X) \).
Mutual information can also be expressed in terms of the joint probability distribution:
\[
I(X; Y) = \sum_{x \in X} \sum_{y \in Y} p(x, y) \log_2 \left( \frac{p(x, y)}{p(x) p(y)} \right),
\]
where \( p(x) \) and \( p(y) \) are the marginal probabilities of \( X \) and \( Y \), respectively.
Mutual information measures how much knowing \( Y \) reduces the uncertainty about \( X \). If \( X \) and \( Y \) are independent, then \( I(X; Y) = 0 \), because knowing \( Y \) provides no information about \( X \).

\medskip

The information-theoretic understanding of entropy  has many applications to probability theory  and statistical mechanics. For example imagine we are looking for a probability distribution function to model a random system and all we know about this unknown distribution is that it satisfies certain {\it constraints.} Then the  {\it maximum entropy principle} asserts that the best distribution to choose is the one that has maximum entropy. Choosing a distribution with lower entropy means that we know more about the system than we are entitled to know, and this is not reasonable of course. As a simple application we note that     the Boltzmann-Gibbs distribution can be derived using the maximum entropy principle.  This is the  probability distribution 
\begin{equation} P(\sigma) = \frac{1}{Z} e^{-\beta H(\sigma)}, \label{bgdist}
\end{equation}
for a system to be in equilibrium   in a heat  bath with fixed inverse temperature $\beta = \frac{1}{kT}$. 
Here $\sigma$ is a microstate, $H$ is the energy, $k$ is Boltzmann's constant,  $T$ is the absolute temperature, and 
$$Z =\sum_{\sigma} e^{-\beta H(\sigma)}$$ is the partition function. It can be shown, using a Lagrange multiplier argument, that among all  distributions with a fixed average energy, the Boltzmann-Gibbs distribution $P$  given by  \eqref{bgdist} is the unique distribution with   maximum entropy.

\section{Von Neumann entropy}
\label{VNEntropy1}

\begin{quote}
{\it ``In the Spring of 1927, Hilbert enlisted both Nordheim, and the recently arrived prodigy
Johann von Neumann (whose formalist credentials were hardly in doubt, given his work
on the axiomatization of set theory) in realizing a reworking of Jordan’s Neue Begründung
which would both clarify the axiomatic structure proposed by Jordan, and then show the
consistency of these axioms by exhibiting an analytic realization of the axioms in terms of
mathematically well-defined operations."}\footnote{Anthony Duncan. {\it Von Neumann’s 1927 Trilogy on the
Foundations of Quantum Mechanics.
Annotated Translations.}} 
\end{quote}

In the above sections, we discussed   the classical theory of entropy and its role in thermodynamics, the kinetic theory of gases, classical statistical mechanics, and information theory. However, the world as we know it is inherently quantum, and its classical description is merely an approximation to the underlying quantum reality. This raises an important question: how can the concept of entropy be extended to the quantum domain? A broader question emerges: how should the quantum version of statistical mechanics be formulated?

\medskip

As discussed earlier, von Neumann and Weyl were among the first to understand the mathematical foundations of quantum mechanics, rooted in the theory of unbounded operators on Hilbert space. Von Neumann, in particular, was known for his  attention to mathematical rigor. It was therefore natural for him to take the first steps in what we now call \textit{quantum statistical mechanics}, introducing the concept of \textit{quantum entropy}.

\medskip

To understand von Neumann's definition of entropy, we must first recall that in quantum mechanics, the (pure) states of a system are described by rays, i.e., one-dimensional subspaces in a complex Hilbert space, while observables correspond to (unbounded) selfadjoint operators on the Hilbert space. The rays serve as quantum analogues of points in the classical phase space, and selfadjoint operators parallel real-valued functions on this space. But what is the quantum analogue of a statistical state? More precisely, what corresponds to a probability distribution on the classical phase space, also known as an {\it ensemble}?

\medskip 
In 1927,\footnote{J. von Neumann. {\it Wahrscheinlichkeitstheoretischer Aufbau der Quantenmechanik}, G\"{o}ttinger Nachrichten, 1927, pp. 245--272. } von Neumann proposed that a statistical state for a quantum system, a {\it quantum ensemble},  should be represented by a \textit{density operator} $\rho$, which,   by definition,  is a positive trace-class operator satisfying:
\[
\rho \geq 0, \quad \text{Tr}(\rho) = 1.
\]

These operators, also known as \textit{density matrices}, describe both \textit{pure states} and \textit{mixed states} in quantum mechanics. A pure state given by a unit vector $\ket{\Psi}$ in the Hilbert space corresponds to a density operator $\rho$  which is simply the orthogonal projection onto the one-dimensional subspace  defined  by 
$\ket{\Psi}$. In   Dirac's notation, it is written as 
\[
\rho = \ket{\Psi}\bra{\Psi}.
\]
This is analogous to a Dirac delta measure, a {\it pure state}  in classical statistical mechanics.  More generally, any density operator can be expressed in terms of its spectral decomposition as
\[
\rho = \sum_{i=1}^\infty p_i \ket{\Psi_i}\bra{\Psi_i},
\]
where the $p_i$ are non-negative eigenvalues (probabilities) summing to 1, and the $\ket{\Psi_i}$ form an orthonormal basis for the Hilbert space.  This establishes a bridge between classical probability distributions and quantum density operators, encapsulating our partial knowledge of a quantum system.

\medskip

The {\it expectation value} of an observable $A$ in a state $\rho$ is given by:
\[
\langle A \rangle = \text{Tr}(\rho A) = \sum_i p_i \bra{\Psi_i} A \ket{\Psi_i}.
\]
This formula is the exact quantum analogue of the classical expectation value $ \langle f \rangle = \int f \rho$, where $f$ is a classical observable and $\rho$ is a density function. The dynamics of the quantum  states  $\rho$ is  governed by the quantum analogue of Liouville's equation in classical mechanics:
\[
i\hbar \frac{\partial \rho}{\partial t} = [H, \rho],
\]
where $H$ is the system's Hamiltonian. This is a generalization of Schr\"odinger's equation that governs the evolution of pure states in quantum mechanics.  From Liouville's equation we can derive {\it Ehrenfest's theorem} for the evolution of expectation values of an observable $A$, namely 
\[
i\hbar \frac{ d }{dt}  \langle A \rangle= \langle [A,  H] \rangle.
\]

\medskip 

In 1927, von Neumann published a trilogy of papers that laid the rigorous mathematical foundations of quantum mechanics---foundations that remain central to the theory to this day. These works, recently made available in  English translations,\endnote{Anthony Duncan, \textit{Von Neumann’s 1927 Trilogy on the Foundations of Quantum Mechanics. Annotated Translations}.} offer a comprehensive account of von Neumann's  conceptual framework for quantum mechanics. In the first paper, he recasts the basic notions of quantum theory, namely the notions of states, observables, and measurements, within the formal structure of Hilbert space, thereby establishing a setting that remains universally accepted today. The second paper, which we cited above,  develops the operator formalism, introducing the theory of mixed states and density operators, as well as the fundamental idea of measurement-induced disturbance. It is in the third paper of 
this series\footnote{{\it Thermodynamik quantenmechanischer Gesamtheiten} (Thermodynamics of Quantum Mechanical Ensembles), Nachrichten von der Gesellschaft der Wissenschaften zu Göttingen, 1927,  273-291.} that von Neumann introduces his quantum entropy formula for density operators:
\begin{eqnarray}
S(\rho) = -k \, \mathrm{Tr}(\rho \log \rho),  \label{VNEntropy}
\end{eqnarray}
where $k$ is Boltzmann's constant (Chapter \ref{quantumtheory} took $k=1$). This entropy is a quantitative measure of the mixedness, disorder, or lack of information associated with a quantum state 
defined by \( \rho \). This formula is the quantum analogue of  the Boltzmann-Gibbs entropy formula  
$$S(\rho) = -k \int \rho \log \rho$$
 in classical statistical mechanics,  which itself is rooted in Boltzmann's H-function  \eqref{BEntropy3} in the kinetic theory of gases. 
Using the spectral decomposition of $\rho$, we can write \eqref{VNEntropy} as: 
\[
S(\rho) = - k \sum_i p_i \log p_i,
\]
where $p_i$ are the eigenvalues of $\rho$, connecting  von Neumann entropy with Shannon   entropy,  which we introduced earlier in this chapter.

\medskip 
The 
von Neumann entropy has the following properties: 
\begin{itemize}

\item \emph{Non-negativity}: $S(\rho) \geq 0$, with equality if and only if $\rho$ is a pure state.

\item \emph{Unitary invariance}: $S(\rho) = S(U\rho U^*)$ for any unitary operator $U$.

\item \emph{Additivity}: for independent systems $A$ and $B$,
   \[
   S(\rho_{AB}) = S(\rho_A) + S(\rho_B),
   \]
   where $\rho_{AB} = \rho_A \otimes \rho_B$. Thus, entropy remains an extensive quantity.

\item \emph{Conservation in reversible processes}: under unitary evolution governed by $i\hbar \frac{\partial \rho}{\partial t} = [H, \rho]$, entropy is conserved. This reflects the quantum analogue of conservation of entropy  in reversible processes in classical thermodynamics.

%\item {Irreversibility in open systems}: In open quantum systems or those with time-dependent Hamiltonians, entropy %can increase due to interactions with the environment. The dynamics of such systems are often described by %quantum master equations, such as the Lindblad equation:

 %  \[
 %  \frac{\partial \rho}{\partial t} = -i[H, \rho] + \mathcal{L}(\rho),
  % \]

  % where $\mathcal{L}(\rho)$ accounts for dissipative processes. This provides a quantum foundation for irreversibility %and entropy increase, analogous to the second law of thermodynamics.

\end{itemize}

\medskip

The  \textit{quantum relative entropy} of  density operators  \( \rho \) and \( \sigma \)  is  defined as 
\[
S(\rho || \sigma) = \text{Tr}(\rho (\log \rho - \log \sigma)),
\]
with $S(\rho || \sigma)=+\infty$ unless the support of $\rho$ lies in that of $\sigma$.

Let us list some of the properties of relative entropy:

\begin{itemize}
    \item \emph{Non-negativity}: \( S(\rho || \sigma) \geq 0 \), with equality if and only if \( \rho = \sigma \).
    \item \emph{Monotonicity}: Under a completely positive trace-preserving (CPTP) map \( \Phi \), the relative entropy decreases:
    \[
    S(\Phi(\rho) || \Phi(\sigma)) \leq S(\rho || \sigma).
    \]
    This is known as the \emph{data processing inequality}.
    \item \emph{Asymmetry}: Relative entropy is not symmetric, i.e., in general \( S(\rho || \sigma) \neq S(\sigma || \rho) \).
\end{itemize}

%Given a density operator  \( \rho \) for a bipartite system, its  \emph{relative entropy of entanglement} is defined as:
% \[
% E_R(\rho) = \min_{\sigma \in \mathcal{S}} S(\rho || \sigma),
% \]
% where the minimization is over the set \( \mathcal{S} \) of separable states. This provides a way to measure how entangled a state is relative to the closest %separable state. 

%Relative entropy can be interpreted as the \emph{quantum Kullback–Leibler divergence}, which measures how %distinguishable the state \( \rho \) is from the reference state \( \sigma \). In thermodynamics, relative entropy is %related to the free energy difference between two states.
%Both von Neumann entropy and relative entropy are crucial in the study of quantum entanglement, particularly in %characterizing how much entanglement exists between subsystems and how distinguishable different quantum %states are.

%Von Neumann entropy and relative entropy play important roles in \emph{entanglement distillation} and %\emph{entanglement dilution}. These processes quantify the number of maximally entangled states that can be %extracted from a quantum state or the resources required to create a given entangled state.

\medskip

Two  of the most important quantum ensembles  are  the {\it canonical ensemble}, also known as the Boltzmann-Gibbs ensemble,  and the {\it microcanonical ensemble}.  A quantum system that is in thermal equilibrium with a heat bath at temperature $T$ is    described by the canonical ensemble   
$$ \rho = \frac{1}{Z} \, e^{- \beta H},$$
where $H$ is the Hamiltonian of the system, $\beta = \frac{1}{kT}$ is the `inverse temperature,'  and
$$Z= \text{Tr} (e^{-\beta H})$$
 is the partition function.  As for the microcanonical ensemble, it is the normalized projection onto the eigenspace of $H$ for a given energy $E$. When this energy level is non-degenerate, it is a pure state defined by an energy eigenstate:
$$ \rho = \ket{\psi}\bra{\psi},   \quad \qquad H \ket{\psi} = E  \ket{\psi}.$$  
 It describes a quantum system that is at a fixed energy $ E$.

\medskip 

Von Neumann entropy, in combination with the maximum entropy principle, can be used to understand better the nature of the Boltzmann-Gibbs state as the unique solution to an optimization  problem.  We  want to maximize $ S(\rho)$  under   the constraints
$$\langle H \rangle:  = \text{Tr}(H \rho)=E, \qquad   \rho \geq 0,  \qquad   \text{Tr}(\rho) =1.$$ 
And the unique solution is the state  
$$ \rho = \frac{1}{Z} \, e^{- \beta H}.$$
The value of $\beta$ is fixed by the average energy $E$,
$$ \langle H \rangle =  \frac{1}{Z} \text{Tr}(H e^{-\beta H})  = E.   $$
The von Neumann entropy and the average energy of the canonical ensemble  are related  by
$$  F= E- TS,$$
or equivalently 
$$ S(\rho) = k\beta \langle H \rangle - k\beta F.$$
Here    the {\it free energy}  $F$ is defined as $F= -\frac{1}{\beta} \log Z$.  Defining the free energy of any state $\sigma$ by $F(\sigma)=\text{Tr}(\sigma H)-TS(\sigma)$, one finds $F(\sigma)-F=kT\,S(\sigma || \rho)\geq 0$, which shows that the canonical ensemble $\rho$ minimizes the free energy among all states.  As we saw in the classical case, the  tendency  of a system to maximize its entropy goes  hand in hand with its tendency  to minimize its  free energy. At low temperatures the tendency is to minimize the energy, while at high temperatures the system wants to maximize  its entropy. 

\medskip

The discovery of the \textit{Bekenstein-Hawking entropy} was a profound insight in black hole thermodynamics, bridging the gap between \textit{general relativity}, \textit{thermodynamics}, and \textit{quantum theory}. In 1972, Jacob Bekenstein, following an intriguing remark by his graduate supervisor John Wheeler,  proposed that black holes should have an entropy proportional to the area of their event horizons, rather than their volume, leading to the idea that the entropy of a black hole is fundamentally related to its surface area. This was later confirmed by Stephen Hawking through his discovery of \textit{Hawking radiation}.
The \textit{Bekenstein-Hawking entropy} \( S_{\text{BH}} \) is given by:
\[
S_{\text{BH}} = \frac{k A}{4 l_P^2},
\]
where:
    \( k \) is the \textit{Boltzmann constant},
    \( A \) is the \textit{surface area} of the black hole's event horizon, and 
    \( l_P = \sqrt{\frac{\hbar G}{c^3}} \) is the \textit{Planck length}, combining \( \hbar \), \( G \), and \( c \).
This formula implies that the entropy of a black hole is proportional to its horizon area, linking thermodynamics with gravity and quantum mechanics.

\medskip

  \begin{figure}[H]
\begin{center}
\includegraphics[scale=0.2]{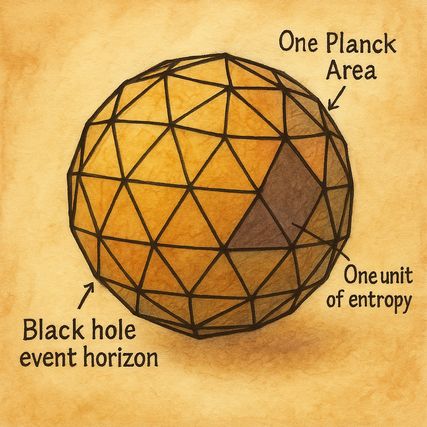}
\end{center}
\caption{The Bekenstein-Hawking formula states that   the entropy of a black hole is proportional to the number of Planck areas that it would take to cover the black hole's event horizon.}
\end{figure}

In 1974, Hawking showed that black holes emit \textit{thermal radiation} with a temperature:
\[
T_{\text{H}} = \frac{\hbar c^3}{8 \pi G M k},
\]
for a black hole of mass \( M \) without rotation or charge (a Schwarzschild black hole). This radiation, known as \textit{Hawking radiation}, implies that black holes lose mass over time, eventually evaporating, which raises important questions about quantum information.
Hawking radiation leads to the so-called \textit{black hole information paradox}. The radiation is purely thermal, suggesting that the information about the matter falling into the black hole could be lost, violating \textit{unitarity} in quantum mechanics. This paradox challenges the unification of quantum mechanics and general relativity.
The Bekenstein-Hawking entropy suggests that a quantum theory of gravity must incorporate thermodynamics and information theory at a fundamental level. Key questions include: 
     What are the \textit{microscopic degrees of freedom} responsible for black   hole entropy?
    How can \textit{quantum gravity} resolve the \textit{information paradox}? And finally, 
     can Hawking radiation be understood within a consistent quantum theory of gravity?
Resolving these questions is central to understanding the quantum aspects of spacetime.

% Comparison of Thermodynamics and Quantum Statistical Mechanics

%\renewcommand{\arraystretch}{1.2}
%\begin{center}
%\begin{tabular}{@{}lll@{}}
%Quantity & Classical Expression & Quantum Expression \\
%State description & \( p(x) \,\text{probability density} \) & \( \rho \, \, \text{density operator} \) \\
%Entropy & \( S = -k \sum p(x) \log p(x) \) & \( S = -k \, \mathrm{Tr}(\rho \log \rho) \) \\
%Partition function & \( Z = \sum e^{-\beta E_i} \) & \( Z = \mathrm{Tr}(e^{-\beta H}) \) \\
%Internal energy & \( U = \sum p(x) E(x) = -\frac{\partial}{\partial \beta} \log Z \) & \( U = \mathrm{Tr}(\rho H) = -%\frac{\partial}{\partial \beta} \log Z \) \\
%Helmholtz free energy & \( F = -kT \log Z \) & \( F = -kT \log Z \) \\
%Gibbs free energy & \( G = F + PV \) & \( G = F + PV \) \\
%Enthalpy & \( H = U + PV \) & \( H = U + PV \) \\
%Pressure & \( P = -\left(\frac{\partial F}{\partial V}\right)_T \) & \( P = -\left(\frac{\partial F}{\partial V}\right)_T \) \\
%\end{tabular}
%\end{center}

\section{Entanglement}\label{sectentang}

The concept of \emph{entanglement} (\emph{Verschränkung} in German) was  first introduced by {Erwin Schrödinger} in 1935, in response to the famous {Einstein-Podolsky-Rosen (EPR) paradox}. 
In his seminal paper \emph{Discussion of Probability Relations between Separated Systems}\endnote{E. Schrödinger, \emph{Discussion of Probability Relations between Separated Systems}, Proc. Camb. Phil. Soc. {31} (1935), 555--563.}, Schrödinger wrote:

\begin{quote}
\emph{``When two systems, of which we know the states by their respective representatives, enter into temporary physical interaction due to known forces… I would not call that [entanglement] one but rather the characteristic trait of quantum mechanics, the one that enforces its entire departure from classical lines of thought.”}
\end{quote}
Schrödinger recognized that quantum mechanics predicts the existence of non-separable correlations between spatially separated systems, correlations that defy classical intuitions about locality and realism. 
{John S. Bell} clarified the physical implications of entanglement by deriving \emph{Bell's inequalities}\endnote{J. S. Bell, \emph{On the Einstein Podolsky Rosen Paradox}, Physics \textbf{1} (1964), 195--200.}, which any \emph{local hidden-variable theory} must satisfy. Quantum mechanics predicts violations of these inequalities for appropriately chosen entangled states, implying that no local hidden-variable theory can reproduce all quantum predictions.
In the early 1980s, {Alain Aspect} and collaborators performed a series of experiments\endnote{A. Aspect, P. Grangier, and G. Roger, \emph{Experimental Realization of Einstein--Podolsky--Rosen--Bohm Gedankenexperiment: A New Violation of Bell's Inequalities}, Phys. Rev. Lett. \textbf{49} (1982), 91--94.} confirming violations of Bell's inequalities using entangled photons, establishing entanglement as a physically observable, non-classical phenomenon.

\medskip 

In this regard  we should also mention the work of Gisin and his collaborators on testing the speed of quantum ``spooky action.'' 
The experiment was performed by Salart, Baas, Branciard, Gisin, and Zbinden\footnote{Nature {454}, 861--864, 2008.}, distributing entangled photons between \emph{two stations} located roughly $18\,\text{km}$ apart (in Satigny and Jussy, near Geneva). The fibers leading from the source to the two stations were equalized in length, so that the arrival times agree to within a few hundred picoseconds.
If one assumes that entanglement correlations arise from some hidden signal propagating between the measurement stations, defined in some privileged reference frame, one can bound its speed. The runs of this experiment covered a full rotation of the Earth and thus every such frame, and for any of them in which the Earth moves slower than $10^{-3}c$ they give
\[
v_\text{signal} \ge 10{,}000 \times c\,,
\]
where $c$ is the speed of light.
The measurement violated Bell inequalities, confirming the entangled nature of the state. The precise equalization of the fibers excludes, in any such frame, any explanation based on signals traveling slower than roughly $10^4 c$. This result, while not implying superluminal communication (entanglement does not carry usable information), strengthens the evidence for genuine quantum \emph{nonlocality}, making any local hidden-variable theory highly implausible.

  \begin{figure}[H]
\begin{center}
\includegraphics[width=0.85\textwidth]{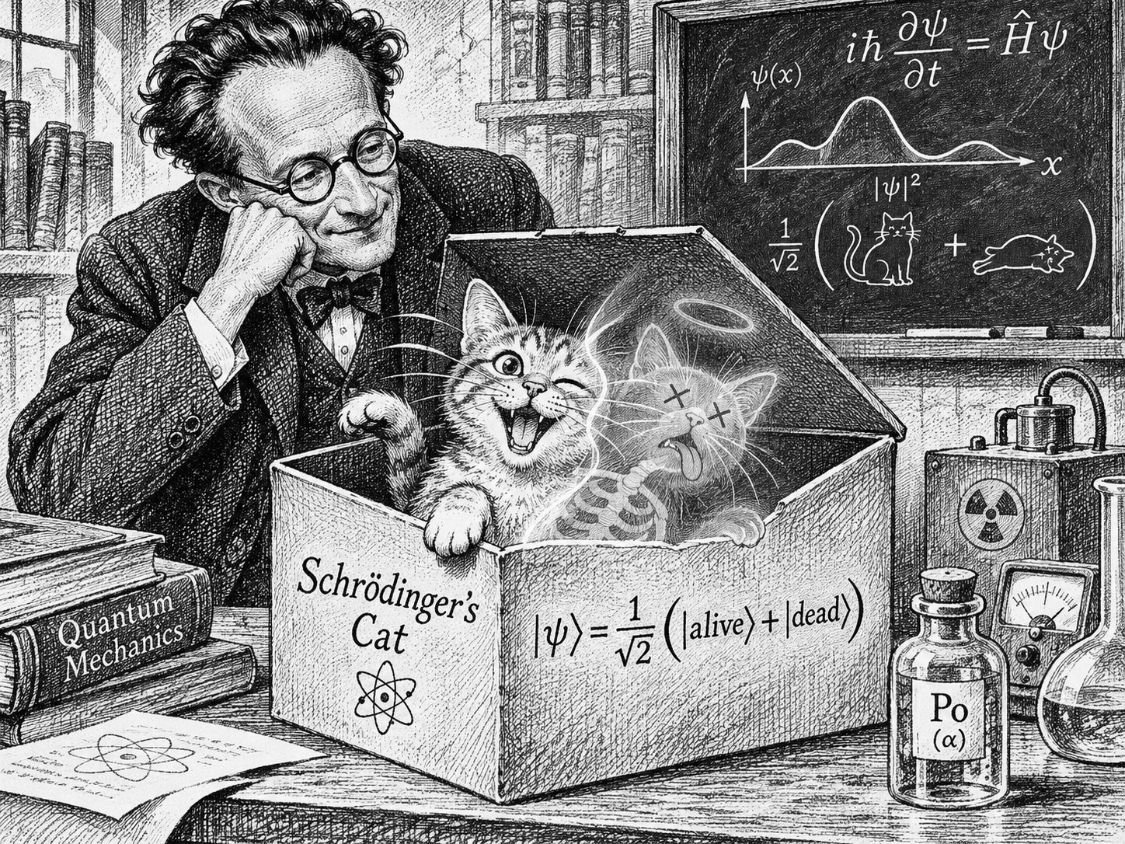}
\end{center}
\caption{
An imagined picture of Erwin Schrödinger with his cat. Schrödinger’s cat is a famous thought experiment devised by Erwin Schrödinger in 1935 to illustrate the peculiar implications of quantum mechanics, particularly the principle of superposition. He imagined a cat placed inside a sealed box with a radioactive atom, a Geiger counter, a vial of poison, and a hammer mechanism. If the atom decays, the Geiger counter triggers the hammer to break the vial, releasing the poison and killing the cat; if the atom does not decay, the cat remains alive. According to quantum mechanics, until the box is opened and an observation is made, the atom exists in a superposition of decayed and undecayed states, and consequently, the cat is simultaneously alive and dead. Schrödinger introduced this paradox to highlight the apparent absurdity of applying quantum principles at the macroscopic scale and to provoke discussion about the role of measurement and observation in determining physical reality.}
\end{figure}

\medskip 

Mathematically, entanglement for pure states can be defined as  follows. Let $\mathcal{H} = \mathcal{H}_A \otimes \mathcal{H}_B$ be the Hilbert space of a composite quantum system, with subsystems $A$ and $B$. A pure state $|\Psi\rangle \in \mathcal{H}$ is \emph{separable} if it can be written as:
\[
|\Psi\rangle = |\psi_A\rangle \otimes |\psi_B\rangle.
\]
Otherwise, $|\Psi\rangle$ is called \emph{entangled}. We see that,  purely mathematically,  entanglement      is a feature of tensor products  of vector spaces,  
a property that is totally absent in the classical case, namely in the Cartesian product of sets.  
For a mixed state described by a density operator $\rho$, the state is \emph{separable} if it admits a convex decomposition into product states:
\[
\rho = \sum_{i} p_i \, \rho_A^{(i)} \otimes \rho_B^{(i)},
\]
with $p_i \geq 0$, $\sum_i p_i = 1$, and $\rho_A^{(i)}$, $\rho_B^{(i)}$ density matrices on $\mathcal{H}_A$ and $\mathcal{H}_B$, respectively. Otherwise $\rho$ is called entangled.

\medskip

Now let us see how entropy  can be seen  as a measure of entanglement. 
Given a pure state $|\Psi\rangle \in \mathcal{H}_A \otimes \mathcal{H}_B$, with $\mathcal{H}_A$ and $\mathcal{H}_B$ finite-dimensional, the entanglement between subsystems can be quantified via the \emph{von Neumann entropy} of the reduced density operator:
\[
S_A = - \mathrm{Tr} \left( \rho_A \log \rho_A \right),
\]
where 
\[
\rho_A = \mathrm{Tr}_B \left( |\Psi\rangle \langle \Psi| \right),
\]
and $\mathrm{Tr}_B: B(\mathcal{H}_A \otimes \mathcal{H}_B) \to B(\mathcal{H}_A)$ is the partial trace. 
For example, consider the maximally entangled {\it Bell state}:
\[
|\psi\rangle = \frac{1}{\sqrt{2}}(|00\rangle + |11\rangle).
\]
The reduced density operator for subsystem $A$ is:
\[
\rho_A = \mathrm{Tr}_B(|\psi\rangle \langle \psi|) = \frac{1}{2} (|0\rangle \langle 0| + |1\rangle \langle 1|).
\]
The von Neumann entropy of $\rho_A$ is (setting $k=1$):
\[
S(\rho_A) = - \mathrm{Tr}(\rho_A \log \rho_A) = \log 2,
\]
indicating maximal entanglement between $A$ and $B$.

\medskip 

In general, for bipartite pure states, the von Neumann entropy of the reduced density operator is a good measure of entanglement. If $S(\rho_A) = 0$, the subsystems $A$ and $B$ are unentangled. If $S(\rho_A) > 0$, they are entangled. For maximally entangled states, the entropy is maximal:
\[
S(\rho_A) = \log d,
\]
where $d=\min(\dim\mathcal{H}_A,\dim\mathcal{H}_B)$.

\medskip 

In the previous section we defined the \emph{relative entropy} of two density operators $\rho$ and $\sigma$ as:
\[
S(\rho || \sigma) = \mathrm{Tr}(\rho (\log \rho - \log \sigma)).
\]

We can use $S$ to define  the \emph{relative entropy of entanglement} for a density operator $\rho$ as:
\[
E_R(\rho) = \min_{\sigma \in \mathcal{S}} S(\rho || \sigma),
\]
where the minimization is over the set $\mathcal{S}$ of separable states.  This provides a way to measure how entangled a state is, relative to the closest separable state.

\medskip 

 As we saw above, in  quantum systems with  finite degrees of freedom, relative entropy and entanglement measures rely on traces and density matrices. However, in the setting of systems with infinite degrees of freedom, particularly type III von Neumann algebras, where no normal trace exists, these notions require a deeper, more abstract formulation. Huzihiro Araki's 1975 work provides the right formulation.\endnote{H. Araki, \emph{Relative Entropy of States of von Neumann Algebras}, Publ. RIMS Kyoto Univ. {11} (1976), 809--833.  O. Bratteli, D. Robinson, \emph{Operator Algebras and Quantum Statistical Mechanics, Vol. II}, Springer, 1981.}
Let $\mathcal{M}$ be a von Neumann algebra, possibly of type III. The construction of H. Araki relies in a crucial manner on Connes's  theorem which we discussed in Chapter \ref{VNRings}, Section \ref{typethree}, and the unitary cocycle $(\mathrm{D} \varphi: \mathrm{D} \psi)_t$ for a pair of faithful normal states $\varphi$ and $\psi$ on $\mathcal{M}$, the Radon-Nikodym cocycle given by this theorem, which among its properties conjugates the modular evolutions $$(\mathrm{D} \varphi: \mathrm{D} \psi)_t \sigma_t^\psi(x)(\mathrm{D} \varphi: \mathrm{D} \psi)_t^*=\sigma_t^\varphi(x).$$
One defines the relative modular operator $\Delta_{\Phi, \Psi}$ of cyclic and separating vector representatives $\Phi$ and $\Psi$ of $\varphi$ and $\psi$ so that  $$\left(\Delta_{\Phi, \Psi}\right)^{i t}=(\mathrm{D} \varphi: \mathrm{D} \psi)_t\Delta_{\Psi}^{i t}. $$
H. Araki defines the \emph{relative entropy} as
\[
S(\varphi / \psi) \equiv-\left(\Psi,\left(\log \Delta_{\Phi, \Psi}\right) \Psi\right),
\]
which, since by construction $\Delta_{\Psi}^{i t} \Psi=\Psi$, is computed directly from the derivative at $t=0$ of the function $\psi((\mathrm{D} \varphi: \mathrm{D} \psi)_t)$ 
\begin{equation}\label{linkc}
S(\varphi / \psi) =i(\partial_t)_{t=0}\left(\psi((\mathrm{D} \varphi: \mathrm{D} \psi)_t)\right)
\end{equation}
and is independent of the choice of the vectors ${\Phi, \Psi}$ implementing the states.
This definition generalizes the  relative entropy from finite-dimensional quantum theory,  which we defined in the last section, to arbitrary von Neumann algebras, including type III algebras, but one needs to be careful with notation  since Araki writes for the finite-dimensional case 
$$S\left(\rho_\varphi / \rho_\psi\right)=\operatorname{tr}\left(\rho_\psi \log \rho_\psi\right)-\operatorname{tr}\left(\rho_\psi \log \rho_\varphi\right),$$
which means a switch of the states in the notation $S(\varphi / \psi):=S(\psi \Vert  \varphi)$.

\medskip

The relative entropy satisfies, for normal states $\omega, \omega'$ of $\mathcal{N}$\endnote{Araki's definition extends to normal states that are not faithful: H. Araki, \emph{Relative Entropy for States of von Neumann Algebras II}, Publ. RIMS Kyoto Univ. {13} (1977), 173-192.}:
\begin{itemize}
    \item \emph{Positivity}: $S(\omega \Vert \omega') \geq 0$, with equality if and only if $\omega = \omega'$.
    \item \emph{Convexity}: Joint convexity in $(\omega, \omega')$.
    \item \emph{Monotonicity}: For any completely positive, normal, unital map $\Lambda: \mathcal{M} \to \mathcal{N}$,
    \[
    S(\omega \circ \Lambda \Vert \omega' \circ \Lambda) \leq S(\omega \Vert \omega').
    \]
\end{itemize}

\medskip 
In bipartite systems with von Neumann algebras $\mathcal{M}_A$ and $\mathcal{M}_B$, entanglement can be quantified using relative entropy.
The \emph{relative entropy of entanglement} for a state $\omega$ on $\mathcal{M}_A \otimes \mathcal{M}_B$ is defined as:
\[
E_R(\omega) = \inf_{\sigma \in \mathcal{S}} S(\omega \Vert \sigma),
\]
where $\mathcal{S}$ is the set of separable states, and $S(\omega \Vert \sigma)$ is Araki's relative entropy.
This definition applies even when $\mathcal{M}_A$ and $\mathcal{M}_B$ are type III factors, a typical situation in algebraic quantum field theory.
In fact in algebraic QFT, local algebras are typically type III von Neumann algebras. Araki's formalism allows for rigorous definitions of relative entropy and entanglement in this setting. This turns out to be essential for
    studying entanglement between spacetime regions, and also 
 for connecting quantum information theory with quantum field theory.

\medskip

% In \emph{quantum field theory} (QFT), entanglement entropy is generalized to spatial regions. For a spatial region $A \subset \mathcal{M}$:
% \begin{itemize}
  %  \item The reduced density matrix for $A$ is $\rho_A = \mathrm{Tr}_{\bar{A}} \, \rho$.
  %  \item The entanglement entropy is $S_A = - \mathrm{Tr} ( \rho_A \log \rho_A )$.
% \end{itemize}
% In many QFTs, the entanglement entropy satisfies an \emph{area law}:
%\[
% S_A \sim c \, \frac{\mathrm{Area}(\partial A)}{\epsilon^{d-2}} + \cdots,
%\]
%where $\epsilon$ is a UV cutoff and $d$ is the spacetime dimension.

\section[Classical thermodynamics  and the characteristic-one semifield ${\R_+^{\rm max}}$]{Classical thermodynamics  and the characteristic-one\\ semifield ${\R_+^{\rm max}}$\sectionmark{Thermodynamics and the semifield ${\R_+^{\rm max}}$}}
\sectionmark{Thermodynamics and the semifield ${\R_+^{\rm max}}$}

It is often said that nature is written in the language of mathematics. However, the precise form that this language takes can vary dramatically depending on the physical context. While the framework of quantum mechanics is naturally expressed using the complex numbers and linear algebra, the mathematical structure underlying classical thermodynamics is fundamentally different.

\medskip 

In this section, we explore a striking reformulation of thermodynamic computations. We show that the appropriate algebraic setting is a modification ${\R_+^{\rm max}}$  of the semifield of non-negative real numbers \( \mathbb{R}_{\geq 0} \), in which the usual addition is replaced by the operation of taking the \emph{supremum} 
(or maximum)\endnote{
A \emph{semiring} is a set \( R \) equipped with two binary operations, addition \( + \) and multiplication \( \cdot \), such that:

\begin{enumerate}
  \item \( (R, +) \) is a commutative monoid with identity element \( 0 \)
  \item \( (R, \cdot) \) is a commutative monoid with identity element \( 1 \)
  \item Multiplication distributes over addition:
  \[
  a \cdot (b + c) = a \cdot b + a \cdot c, \quad (a + b) \cdot c = a \cdot c + b \cdot c
  \]
  \item \( 0 \cdot a = a \cdot 0 = 0 \) for all \( a \in R \)
\end{enumerate}

Note: Additive inverses are not required, unlike in a ring.

A \emph{semifield} is a semiring \( F \) such that:

\begin{enumerate}
  \item Every nonzero element \( a \in F \setminus \{0\} \) has a multiplicative inverse, i.e., there exists \( a^{-1} \in F \) such that \( a \cdot a^{-1} = 1 \)
  \item \( (F, +) \) is still a commutative monoid (not necessarily a group)
  \item \( 0 \neq 1 \)
\end{enumerate}

Thus, a semifield generalizes the notion of a field by relaxing the requirement of additive inverses.}. In this idempotent structure, the sum of two elements is simply their maximum:
\[
a \oplus b = \sup(a, b).
\]
In particular, one has \( 1 \oplus 1 = 1 \), reflecting the fact that repeated addition does not accumulate magnitude---a hallmark of so-called \emph{characteristic-one} structures.

\medskip 

This tropical or thermodynamic arithmetic provides a natural home for the Legendre transform, which, as we shall see, plays a central role in classical thermodynamics. The interplay between convexity, duality, and this idempotent algebraic framework sheds new light on the variational principles at the heart of thermal physics.

\subsection*{Energy, entropy, and the role of free energy}

Classical mechanics and classical thermodynamics are both grounded in \emph{variational principles}. In thermodynamics, two such principles capture opposing tendencies which we already met in this chapter: the \emph{minimization of energy} \( U \) and the \emph{maximization of entropy} \( S \). These reflect competing drives in the behavior of physical systems.

\medskip

If only the entropy-increasing tendency (\( \mathrm{d}S > 0 \)) were active, we would expect spontaneous processes to always lead toward states of greater disorder---those with more possible microscopic configurations. Conversely, if only energy minimization (\( \mathrm{d}U < 0 \)) governed the system, spontaneous changes would always involve the release of energy, typically accompanied by an increase in order.

\medskip 

In reality, both tendencies coexist. When a system is in contact with a thermal reservoir at fixed temperature \( T \), the appropriate quantity to consider is the \emph{Helmholtz free energy}, defined by
\[
F = U - TS,
\]
which balances energy and entropy. This potential determines the direction of spontaneous change under constant \( T \) and \( V \). At \emph{low temperatures}, the energy term \( U \) dominates, favoring ordered states. At \emph{high temperatures}, the entropy term \( TS \) takes over, favoring disorder.

\medskip

This interplay explains the structural behavior of matter across temperature scales. At low temperatures, atoms and molecules arrange themselves into orderly, periodic structures---\emph{crystals}---under the influence of intermolecular forces. As temperature increases, thermal vibrations disrupt this order, gradually weakening the crystalline structure. Eventually, the material transitions into a \emph{liquid}, and then into a \emph{gas}, where molecular order largely disappears.

\medskip 

The temperature at which entropy begins to dominate depends on the strength of the attractive forces. Even in gases, some degree of order can persist, for example in the formation of \emph{molecules}---structured groups of atoms. As the temperature rises further, these too dissociate. At the \emph{surface of the Sun} (around \( 5500^{\circ} \mathrm{C} \)), atoms begin to ionize, and in the solar interior (and in the corona) matter exists as a hot plasma---a gaseous mixture of atomic nuclei and free electrons.

\medskip 

The Legendre transform plays a central role in the mathematical formulation of classical thermodynamics. It allows one to switch between different thermodynamic potentials by exchanging natural variables---that is, replacing an extensive variable by its conjugate intensive variable. Similarly, in classical mechanics the Legendre transform turns a Lagrangian system into the corresponding Hamiltonian system. This is essential because different physical situations are best described by different sets of variables.

\medskip 

The \emph{internal energy} \( U \) is naturally a function of entropy \( S \), volume \( V \), and particle number \( N \):
\[
U = U(S, V, N).
\]
If, as above, the system is in contact with a thermal reservoir and the \emph{temperature} \( T \) is fixed, it is natural to use the \emph{Helmholtz free energy} \( F \), defined by:
\[
F = U - TS.
\]
This corresponds to a Legendre transform of \( U \) with respect to \( S \), replacing \( S \) by its conjugate variable:
\[
T = \left( \frac{\partial U}{\partial S} \right)_{V,N}.
\]

Other instances of the role of the Legendre transform are summarized in the following table:

\begin{center}
\renewcommand{\arraystretch}{1.4}
\begin{tabular}{@{}lll@{}}

Potential & Definition & Natural Variables \\

Internal Energy \( U \) & -- & \( S, V, N \) \\
Enthalpy \( H \) & \( U + PV \) & \( S, P, N \) \\
Helmholtz Free Energy \( F \) & \( U - TS \) & \( T, V, N \) \\
Gibbs Free Energy \( G \) & \( U + PV - TS \) & \( T, P, N \) \\

\end{tabular}
\end{center}

\subsection*{The Legendre transform}
As we said above, transforms of this kind establish the correspondence between the Lagrangian and the Hamiltonian formulations of classical mechanics. 
Let \( f: I \rightarrow \mathbb{R} \) be a convex function defined on an interval \( I \subset \mathbb{R} \). The \emph{Legendre transform} of \( f \) is the function \( f^*: I^* \rightarrow \mathbb{R} \) given by
\[
f^*(p) = \sup_{x \in I} \left( px - f(x) \right),
\]
where the domain \( I^* \subset \mathbb{R} \) is defined as
\[
I^* = \left\{ p \in \mathbb{R} : f^*(p) < \infty \right\}.
\]

The function \( f^* \) is also called the \emph{convex conjugate} of \( f \). If \( f \) is differentiable and strictly convex, then, for \( p \) in the range of \( f' \), the supremum is attained at the unique point \( x \) such that \( f'(x) = p \), and the Legendre transform simplifies to:
\[
f^*(p) = px - f(x) \quad \text{with} \quad x = \left( f' \right)^{-1}(p).
\]

It can be shown that the Legendre transform is {\it involutive} in the sense that $f^{**} = f$ for $f$ lower semicontinuous. 

\subsection*{Idempotent analysis}

The essence of the theory of semiclassical analysis lies in the comparison of quantum systems with their semiclassical counterpart. In the  1980s  V. P. Maslov\footnote{V.~Kolokoltsov, V.~P.~Maslov, {\em Idempotent analysis and its applications}.  Mathematics and its Applications, 401. Kluwer Academic Publishers Group, Dordrecht, 1997.} and his collaborators developed a satisfactory algebraic framework which encodes the semiclassical limit of quantum mechanics. They called it idempotent analysis.   The source of the variational formulations of  mechanics in the classical limit  is the behavior of  sums of exponentials
 $$
\sum e^{-\frac{ L_j}{ \hbar}} \sim e^{-\frac{ \inf L_j}{ \hbar}}, \  \ \text{when}\ \ \hbar\to 0,
$$ 
which are, when $\hbar\to 0$, dominated by the contribution of the minimum of $L$. The starting observation is that one can encode this fundamental principle by simply conjugating the addition of numbers by the power operation $x\mapsto x^\epsilon$ and passing to the limit when $\epsilon\to 0$, an operation called \emph{dequantization}.   The new addition of positive real numbers is 
$$
\lim_{\epsilon \to 0}\left(x^{\frac 1\epsilon}+y^{\frac 1\epsilon}\right)^\epsilon=\max \{x,y\}=x\vee y
$$
and one recovers the semifield ${\R_+^{\rm max}}$ as the natural home for semiclassical analysis.
The  superposition principle of quantum mechanics, \ie addition of vectors in Hilbert space,  now makes sense  in the limit and moreover the ``fixed point argument" proof of the Perron-Frobenius theorem works over ${\R_+^{\rm max}}$ and shows that irreducible compact operators have one and only one eigenvalue\footnote{As mentioned below, this result was obtained already for matrices in 1962 by R. Cuninghame-Green.}, thus reconciling classical determinism with the quantum variability. But the most striking discovery of this school of Maslov, Kolokoltsov and Litvinov\footnote{G.~Litvinov, {\em Tropical Mathematics, Idempotent Analysis, Classical Mechanics and Geometry}. Spectral theory and geometric analysis, 159--186, Contemp. Math., 535, Amer. Math. Soc., Providence, RI, 2011.} is that the Legendre transform, which plays a fundamental role in all of physics and in particular in 
 nineteenth-century thermodynamics, is simply the Fourier transform  in the framework of  idempotent analysis! Given any abelian ordered group $H$ we let $H_{\rm max}=H\cup \{-\infty\}$ be the semifield obtained from $H$ by the max-plus construction, \ie the addition is given by the max, and the multiplication by $+$. In particular $\R_{\rm max}$ is isomorphic to ${\R_+^{\rm max}}$ by the exponential map, and Litvinov uses  $\R_{\rm max}$  in place of the isomorphic ${\R_+^{\rm max}}$. He gives the following explanation using the symbol $ \odot $ for the multiplicative structure.
 \begin{quote}
 Let $G=\R^n$, where $\R^n$ is considered as a topological group with respect to the vector addition. The conventional Fourier-Laplace transform is defined as
\begin{equation}\label{litvfourier}
\varphi(x) \mapsto \tilde{\varphi}(\xi)=\int_G e^{i \xi \cdot x} \varphi(x) d x,
\end{equation}
where $e^{i \xi \cdot x}$ is a character of the group $G$, i.e., a solution of the following functional equation:
$$
f(x+y)=f(x) f(y) .
$$
The idempotent analog of this equation is
$$
f(x+y)=f(x) \odot f(y)=f(x)+f(y)
$$
so ``continuous idempotent characters" are linear functionals of the form $x \mapsto \xi \cdot x=\xi_1 x_1+\cdots+\xi_n x_n$. As a result, the transform in \eqref{litvfourier} assumes the form
\begin{equation}\label{litvlegendre}
\varphi(x) \mapsto \tilde{\varphi}(\xi)=\int_G^{\oplus} \xi \cdot x \odot \varphi(x) d x=\sup _{x \in G}(\xi \cdot x+\varphi(x)) .
\end{equation}
The transform in \eqref{litvlegendre} is nothing but the Legendre transform (up to some notation) [...]. The Legendre transform generates an idempotent version of harmonic analysis for the space of convex functions.
\end{quote}

\subsection*{A bit of history}Historically, and besides the uses of ${\R_{\rm max}}$ in idempotent analysis and tropical geometry (the latter is discussed below), an early use of ${\R_{\rm max}}$ occurred around 1960, in the work of R. Cuninghame-Green, then in Sheffield (later in Birmingham)\footnote{R.~Cuninghame-Green,  {\em Minimax algebra},
Lecture Notes in Economics and Mathematical Systems, Volume 166,
Springer, 1979.}, who established the spectral theory of irreducible matrices with entries in ${\R_{\rm max}}$,  and in the sixties, in Leningrad, where Vorobyev used the ${\R_{\rm max}}$ formalism in his work motivated by combinatorial optimization, and proved a fundamental covering theorem. A systematic use of the ${\R_{\rm max}}$ algebra was developed by the  INRIA group\footnote{See S.~Gaubert and M.~Plus,  {\em Methods and applications of (max, +) linear algebra}, STACS 97 (L\"ubeck), Lecture Notes
in Comput. Sci., vol. 1200, Springer, Berlin, 1997,  261--282.} at the beginning of the 1980s  in their work on the modeling  of discrete-event systems.  
One of the early instances, around 1840, of the use of matrices over $\R_{\rm max}$ is the work of C. G. J.~Jacobi\footnote{C. G. J.~Jacobi, {\em De investigando ordine systematis aequationum differentialium vulgarium cujuscunque}, C. G. J. Jacobi's gesammelte Werke, f\"unfter
Band, herausgegeben von K. Weierstrass, Berlin, Druck und Verlag von
Georg Reimer, 1890, p. 193-216.} on optimal assignment problems, where he states 
\begin{quote}\centerline{{\it Problema}}
{\it ``Disponantur nn quantitates $h_k^{(i)}$ quaecunque in schema Quadrati, ita ut habeantur n series horizontales et n series verticales, quarum quaeque est n terminorum. Ex illis quantitatibus eligantur n transversales, \ie in seriebus horizontalibus simul atque verticalibus diversis positae, quod fieri potest 1.2\dots n modis; ex omnibus illis modis quaerendus est is, qui summam n numerorum electorum suppeditet maximam."}
\end{quote}
In other words, given a square matrix $m_{ik}=h_k^{(i)}$ he looks for the maximum over all  permutations $\sigma$  
of the quantity $\sum m_{j\sigma(j)}$. Using the algebraic rules of ${\R_{\rm max}}$ one checks that he is in fact computing the analogue of the determinant for the matrix $m_{ik}$. A perfect definition of the determinant was obtained   
 in the work of Gondran and Minoux\footnote{M.~Gondran, M.~Minoux, {\em L'ind\' ependance lin\' eaire dans les dio\"ides}. (French) Bull. Direction Etudes Rech. S\' er. C Math. Inform. 1978, no. 1, 67–90.}: instead of $\max\sum m_{j\sigma(j)}$ where $\sigma$ runs over all permutations,  one uses the signature of permutations and considers the pair $$({\rm det}_+(m_{ik}),{\rm det}_-(m_{ik})), \  \  {\rm det}_\pm(m_{ik})=\max_{{\rm sign}(\sigma)=\pm} \sum m_{j\sigma(j)}.$$  The remarkable fact is that the Cayley-Hamilton theorem now holds, as the equality of two terms $P_+(m)=P_-(m)$ corresponding to the characteristic polynomial $P=(P_+,P_-)$. Each of the terms $P_\pm(m)\in M_n({\R_{\rm max}})$ is computed from the original matrix $m\in M_n({\R_{\rm max}})$ using the rules of matrices with entries in ${\R_{\rm max}}$ which turn $M_n({\R_{\rm max}})$ into a semiring.

  The contact between the INRIA school and the Maslov school was established in 1992 when Maslov was invited  to  the seminar of Jacques-Louis Lions at the Coll\`ege de France. At the BRIMS HP-Labs workshop on Idempotency in Bristol (1994) organized by J. Gunawardena, several of the early groups of researchers in the field were there, and an animated discussion took place on how the field should be named.
The names “max-plus,” “exotic,” “tropical,” “idempotent” were considered, each one having its drawbacks.

\subsection*{Tropical geometry, Riemann-Roch theorems and the chip-firing game}

The tropical semiring $\N_{\rm min}=\N\cup\{\infty\}$ with the operations $\min$ and $+$ was introduced by Imre Simon\footnote{I.~Simon, {\em Limited subsets of a free monoid}. 
Proc. of the 19th Annual Symposium on Foundations of Computer Science (1978), 143--150.} to solve a decidability problem in rational language theory. His work is at the origin of the term ``tropical" used in tropical geometry, which is now a vast subject. O. Viro has given an excellent introduction\footnote{O.~Viro,  {\em From the sixteenth Hilbert problem to tropical geometry}. Jpn. J. Math. 3 (2008), no. 2, 185–214.} to tropical geometry starting from the sixteenth Hilbert problem.  In its simplest form  a tropical curve is given by a metric graph $\Gamma$ (\ie a graph with a usual line metric on its edges). The natural structure sheaf on $\Gamma$ is the sheaf $\cO$ of real-valued functions which are continuous, convex, piecewise affine with integral slopes. The operations on such functions are given by the pointwise operations of $\R_{\rm max}$-valued functions, \ie $(f\vee g)(x)=f(x)\vee g(x)$ for all $x\in \Gamma$ and similarly  for the product, which is given by pointwise addition. One also adjoins the constant $-\infty$, which plays the role of the zero element in the semirings of sections.

\medskip

One proceeds as in the classical case with the construction of the sheaf $\cK$ of semifields of quotients and finds the same type of functions as above but no longer convex. Cartier divisors make sense and one finds that the order of a section $f$ of $\cK$ at a point $x\in\Gamma$ is given by the sum of the (integer-valued) outgoing slopes. The conceptual explanation of why the discontinuities of the derivative should be interpreted as zeros or poles is due to O. Viro\footnote{O.~Viro, {\em On basic concepts of tropical geometry}. (Russian) Tr. Mat. Inst. Steklova 273 (2011), Sovremennye Problemy Matematiki, 271--303; 
translation in Proc. Steklov Inst. Math. 273 (2011), no. 1, 252–282.}, who showed that it follows automatically if one understands that, as seen when using $\R_{\rm max}$ as the target of a valuation, the sum $x\vee x$ of two equal terms in $\R_{\rm max}$ should be viewed as ambiguous with all values in the interval $[-\infty, x]$ on equal footing.

\medskip

 In their work\footnote{M.~Baker, S.~Norine, {\em Riemann-Roch and Abel-Jacobi theory on a finite graph},  Advances in Mathematics 215 (2007), 766--788.} Baker and Norine proved in the discrete setup of graphs (where $g$ is the genus and $K$ the canonical divisor) the
Riemann-Roch  equality in the form 
\begin{equation}\label{rrgraph}
r(D)-r(K-D)=\deg(D)-g+1,
\end{equation}
where by definition 
%\begin{equation}\label{rD}
$r(D):=\max \{k\mid H^0(D-\tau )\neq \{-\infty\}\qqq \tau \geq 0,\ \deg(\tau)=k\}$
%\end{equation}
and $H^0(D)$ is the $\R_{\rm max}$-module of global sections $f$ of the associated sheaf $\cO_D$, \ie sections of $\cK$ such that $D+(f)\geq 0$. 
The essence of the proof of Baker and Norine is that  the inequality $\deg(D)\geq g$ for a divisor  implies $H^0(D)\neq \{-\infty\}$. Once translated into the language of the chip-firing game,  this fact is equivalent  to the existence of a winning strategy if one assumes that the total sum of dollars attributed to the vertices of the graph is $\geq g$ where $g$ is the genus. 
\subsection*{Riemann-Roch theorem for  the scaling site and continuous dimensions}
The above discussion suggests taking the semifield ${\R_+^{\rm max}}$ seriously as a mathematical structure obtained by altering the basic operation of addition of non-negative real numbers, replacing $x+y$ by  $x\vee y:=\max(x,y)$.  It is of characteristic $1$, \ie $1\vee 1=1$, and contains the smallest semifield of characteristic $1$, namely the Boolean semifield $\B=\{0,1\}$. Moreover, ${\R_+^{\rm max}}$ admits non-trivial automorphisms and one has 
$$
{\rm Gal}_\B({\R_+^{\rm max}}):=\Aut_\B({\R_+^{\rm max}})=\R_+^*, \ \ {{\rm Fr}}_\lambda(x)=x^\lambda \qqq x\in {\R_+^{\rm max}}, \ \lambda \in \R_+^*,
$$
thus providing a first glimpse of an answer to Weil's query\footnote{A.~Weil, {\em Sur la th\'eorie du corps de classes},  J. math. Soc. Japan, t. 3, 1951, p. 1-35.} for an algebraic framework in which the connected component of the idele class group would appear as a Galois group. 
The description of the scaling site $X_\Q$ in terms of the points of the topos  $[0,\infty)\rtimes \N^\times$  is coherent with the extension of scalars, from the Boolean semifield $\B$  to the tropical semifield ${\R_+^{\rm max}}$, of the arithmetic site and it gives a natural structure sheaf on $X_\Q$ whose local sections are given by piecewise affine convex functions.  This allowed  Connes and Consani\footnote{A.~Connes, C.~Consani, \emph{Geometry of the Scaling Site}.  Selecta Math. (N.S.) \textbf{23} (2017), no. 3, 1803--1850.}
 to investigate an adequate version of the Riemann-Roch theorem in characteristic $1$. It was tested by restricting the structure sheaf to the periodic orbits $C_p$ of the scaling flow. One finds that for each prime $p$ the corresponding circle of length $\log p$ is endowed with a quasi-tropical structure which turns this orbit into the analogue $C_p=\R_+^*/p^\Z$ of a classical elliptic curve $\C^*/q^\Z$. In particular  rational functions, divisors, etc.,  all make sense. A new feature is that the degree of a divisor can now be any real number. The Jacobian of $C_p$ (\ie the quotient $J(C_p)$  of the group of divisors of degree $0$ by principal divisors)  is a cyclic group of order $p-1$. For each divisor $D$ there is a corresponding Riemann-Roch problem with solution space $H^0(D)$, and  the continuous dimension ${\mbox{dim}}(H^0(D))$ of this ${\R_{\rm max}}$-module is defined as the limit
\begin{equation}\label{rr1}
{\mbox{dim}}(H^0(D)):=\lim_{n\to \infty} p^{-n}{\mbox{dim}_t}(H^0(D)^{p^n}),
\end{equation}
where $H^0(D)^{p^n}$ is a natural filtration and ${\mbox{dim}_t}(\cE)$ is  the topological dimension of an ${\R_{\rm max}}$-module $\cE$.  One has the following Riemann-Roch formula:

\medskip 

{\bf Theorem}\label{RRperiodic}
{\it $(i)$~Let $D\in {\rm Div}(C_p)$ be a divisor with $\deg(D)\geq 0$. Then the limit in \eqref{rr1} converges and one has  
${\rm dim}(H^0(D))=\deg(D)$.\newline
$(ii)$~The following Riemann-Roch formula holds
\begin{equation*}%\label{rr2}
{\rm dim}(H^0(D))-{\rm dim}(H^0(-D))=\deg(D)\qqq  D\in {\rm Div}(C_p).
\end{equation*}}

\medskip 

The appearance of arbitrary positive real numbers as continuous dimensions in the  Riemann-Roch formula is entirely similar to their appearance, as von Neumann dimensions, in the longitudinal index theorem for foliations\footnote{Connes, Alain,  {\it Sur la théorie non commutative de l'intégration. }(French) Algèbres d'opérateurs (Sém., Les Plans-sur-Bex, 1978), pp. 19-143, Lecture Notes in Math., 725, Springer, Berlin, 1979.} and is due to the density in $\R$ of the subgroup $H_p\subset \Q$ of fractions with denominators that are a power of $p$.

\section[Shannon entropy, the Witt construction in characteristic one and the ``scalars" in quantum field theory]{Shannon entropy, the Witt construction in characteristic one and the ``scalars" in quantum field theory\sectionmark{Shannon entropy and the Witt construction}}
\sectionmark{Shannon entropy and the Witt construction}
We shall explain in this section how Shannon's entropy allows one 
 to develop an analogue of the Witt construction in characteristic one\footnote{Connes, Alain, {\it The Witt construction in characteristic one and quantization}. Noncommutative geometry and global analysis, 83-113, Contemp. Math., 546, Amer. Math. Soc., Providence, RI, 2011.}. In essence it means that one  performs the inverse operation of the dequantization that we explained above. Doing this inverse operation starting from the semifield ${\R_+^{\rm max}}$ underlying classical thermodynamics, one obtains a ring $W({\R_+^{\rm max}})$ pointing toward a field extension of $\mathbb{R}$, which would be the natural home for the values of the many $\hbar$-dependent physical quantities arising in quantum field theory.

 \subsubsection{Classical Witt construction}
 Our first task is to explain a formula which goes back to Teichmüller and which gives an explicit expression for the sum of the multiplicative lifts in the context of strict $p$-rings. Such rings are natural generalizations of the ring $\Z_p$ of $p$-adic integers. A ring $R$ is a strict $p$-ring when $R$ is complete and Hausdorff with respect to the $p$-adic topology, $p$ is not a zero-divisor in $R$, and the residue ring $F=R / p R$ is perfect. The ring $R$ is uniquely determined by $F$ up to canonical isomorphism and there exists a unique multiplicative section $\tau: F \rightarrow R$ of the residue morphism $\epsilon: R \rightarrow F=R / p R$
$$
\tau: F \rightarrow R, \quad \epsilon \circ \tau=\id, \   \tau(x y)=\tau(x) \tau(y), \forall x, y \in F
$$
called the Teichmüller lift. This section $\tau$ allows one to write 
every element $x$ of $R$  uniquely in the form
$$
x=\sum \tau\left(x_n\right) p^n \quad x_n \in F
$$
and this encoding of elements of $R$ 
 gives a canonical bijection $\tilde{\tau}: F[[T]] \rightarrow R$ given by
$$
\tilde{\tau}\left(\sum x_n T^n\right)=\sum \tau\left(x_n\right) p^n.
$$
This expansion in terms of the lifts $ \tau\left(x_n\right) $ should not be confused with the expansion of $p$-adic integers using $p$-adic digits. In particular the new ``digits" used form a multiplicative subset, unlike the ordinary digits (for $p>2$).
While the product of lifts is straightforward since the section $\tau: F \rightarrow R$ is multiplicative, one needs, in order to compute as in a ring of ``analytic functions of $p$," a formula for the addition of Teichmüller lifts. 
The following formula, which goes back to Teichmüller,  allows one to express the sum of two (or more) multiplicative lifts in the form
\begin{equation}\label{teich}
\tau(x)+\tau(y)=\tilde{\tau}\left(\sum_{\alpha \in I_p} w_p(\alpha, T) x^\alpha y^{1-\alpha}\right).
\end{equation}
In this equation the sum inside the parentheses  on  the right-hand side takes place in the formal power series $F[[T]]$; the variable $\alpha$ ranges in 
$$
I_p=\left\{\alpha \in \mathbb{Q} \cap[0,1], \quad \exists n, p^n \alpha \in \mathbb{Z}\right\}
$$
so that, since $F$ is perfect, the terms $x^\alpha y^{1-\alpha}$ make sense. Finally the terms
$$
w_p(\alpha, T) \in \mathbb{F}_p[[T]], \quad \forall \alpha \in I_p
$$
only depend on the prime $p$ and tend to zero at infinity in $\mathbb{F}_p[[T]]$, for the discrete topology in $I_p$, so that the sum \eqref{teich} is convergent. 

\medskip 

As is well known, the algebraic structure of $R$ was functorially reconstructed from that of $F$ by Witt, who showed that the algebraic rules in $R$ are polynomial in terms of the components $X_n$
$$
x=\sum \tau\left(X_n^{p^{-n}}\right) p^n, \quad X_n=x_n^{p^n},
$$
which makes sense since $F$ is perfect. One can in fact, as already noted by Teichmüller, also reconstruct the full algebraic structure of $R$ as a deformation of $F$ depending upon the parameter $T$ using the above formula,  but the corresponding algebraic relations are not so simple to handle, mostly because the map $x \mapsto x^\alpha$ from $F$ to $F$ is an automorphism only when $\alpha$ is a power of $p$. 

 \subsubsection{Witt construction in characteristic one}

We  shall now explain the analogue of the above  Witt construction in characteristic one.  For semifields\footnote{And in general for multiplicatively cancellative semirings.} $R$ of characteristic one the maps $x \mapsto x^n$ are injective endomorphisms for any positive integer $n,$  and it is natural to say that $R$ is perfect when these maps are surjective. It then follows that the fractional powers $x \mapsto x^\alpha$ make sense for any $\alpha \in \mathbb{Q}_{+}^*$ and define automorphisms $\theta_\alpha \in \operatorname{Aut}(R)$. One then solves the functional equation on the coefficients $w(\alpha)$ defined for $\alpha \in \bar{I}=\mathbb{Q} \cap[0,1]$ which ensures that the following analogue of \eqref{teich} defines a deformation of $R$ into a semiring of characteristic zero
$$
x+_w y=\sum_{\alpha \in \bar{I}} w(\alpha) x^\alpha y^{1-\alpha}.
$$
The group of invertible elements of $R$ admits an additional structure: the partial order coming from the additive structure of $R$. The main result is  that, provided the $\theta_s$ extend by continuity to $s \in \mathbb{R}_{+}^*$, all solutions which fulfill the inequality
$
w(\alpha) \geq 1, \quad \forall \alpha \in \mathbb{Q} \cap[0,1]
$
are of the form $$
w(\alpha)=\rho^{S(\alpha)},\  \  S(\alpha)=-\alpha \log (\alpha)-(1-\alpha) \log (1-\alpha)
$$
for some  $\rho \in R, \rho \geq 1$. One recognizes the Shannon entropy function
$$
S(\alpha)=-\alpha \log (\alpha)-(1-\alpha) \log (1-\alpha),
$$
which we discussed at length in this chapter! \newline
Here is the key formula which shows how one recovers the ordinary addition of positive real numbers using only the operations available in ${\R_+^{\rm max}}$:
\begin{equation}\label{entropyplus}
\log \left(e^a+e^b\right)=\sup _{\alpha \in[0,1]} S(\alpha)+\alpha a+(1-\alpha) b,
\end{equation}
which can be written equivalently as
\begin{equation}\label{entropyplus1}
x+y=\sup _{\alpha \in[0,1]}w(\alpha)x^\alpha y^{1-\alpha}, \  \  w(\alpha)=\exp(S(\alpha))=\alpha^{- \alpha}(1-\alpha)^{-(1-\alpha)}.
\end{equation}
The general Witt construction in characteristic  one gives a functor from pairs $(R, \rho)$ of a perfect semiring $R$ of characteristic one and an invertible element $\rho>1$ of $R$ to real Banach algebras.  The construction of the algebra $W(R, \rho)$ involves several operations:\newline
- A completion with respect to a $\rho$-adic distance canonically associated to $\rho$.\newline
- A deformation of the addition involving the $w(\alpha)=\rho^{S(\alpha)}$.\newline
- A symmetrization to obtain a ring from a semiring.\newline
To eliminate the dependence upon $\rho$ in the case  $R=\mathbb{R}_{+}^{\max }$, one considers all values of $\rho$  simultaneously, \ie one lets $\rho=e^T$ where $T>0$ is a parameter. One then has
$$
w(\alpha, T)=\alpha^{-T \alpha}(1-\alpha)^{-T(1-\alpha)},
$$
which depends on the parameter $T$ a bit like the $w_p(\alpha, T)$ in the Witt case. When one computes using the analogue of \eqref{teich}, where the sum is computed in  $\mathbb{R}_{+}^{\max }$, one gets the expression 
\begin{equation}\label{entropyplus2}
x+_w y=\sum_{\alpha \in \bar{I}} w(\alpha, T) x^\alpha y^{1-\alpha}.
\end{equation}
When evaluating the sum of $n$ terms $x_j$ independent of $T$ one obtains
$$
x_1+_w \cdots+_w x_n=\left(\sum x_j^{1 / T}\right)^T.
$$
One can then take 
 all $x_j=1.$  This gives the function $T \mapsto n^T$, thus checking that one is working in characteristic zero.
 In general for elements given by functions $f(T)$ the addition coming from \eqref{entropyplus2} is given by
\begin{equation}\label{entropyplusplus}
\left(f+_w g\right)(T)=\left(f(T)^{1 / T}+g(T)^{1 / T}\right)^T, \forall T.
\end{equation}
 The functions of the form $T \mapsto x^T$ form a subsemiring isomorphic to $\mathbb{R}_{+}$ with its ordinary operations of addition and multiplication. These form the fixed points of the natural extension of the $\theta_\lambda$ as automorphisms given  by
$$
\alpha_\lambda(f)(T)=\theta_\lambda(f(T / \lambda))=f(T / \lambda)^\lambda .
$$
The formula \eqref{entropyplusplus} shows that for each $T>0$ there is a uniquely associated character $\chi_T$ of the ring $W({\R_+^{\rm max}})$, with values in the real numbers with their usual operations, which is given by
$$
\chi_T(f)=f(T)^{1 / T}
$$
and one can use the characters $\chi_T$ to represent the elements of the extension $W({\R_+^{\rm max}})$ as functions of $T$ with the ordinary operations of pointwise sum and product. In this representation the functions $\tau(x)$, which were independent of $T$, are represented by
$$
T \mapsto \chi_T(\tau(x))=x^{1 / T}.
$$
Such functions $\tau(x)$ are the analogues of the Teichmüller lifts and they generate the field formed of fractions of the form
$$
\chi_T(f)=\left(\sum \lambda_j e^{-s_j / T}\right) /\left(\sum \mu_j e^{-t_j / T}\right),
$$
where the coefficients $\lambda, \mu$ are rational numbers and the exponents $s, t$ are real numbers, $\chi_T$ being defined on such a fraction only where its denominator does not vanish. Such fractions, with the coefficients $\lambda, \mu$ real, give a first hint toward the sought-for extension of the real numbers, but one should relax the requirement that the sums involved are finite. The key examples to be covered come from quantum physics and are given by functional integrals which are typically of the form 
$$
Z(J)=\left(\int \exp \left(-\frac{S(\phi)-\langle J, \phi\rangle}{\hbar}\right) \mathcal{D}[\phi]\right) /\left(\int \exp \left(-\frac{S(\phi)}{\hbar}\right) \mathcal{D}[\phi]\right).
$$
This suggests that, in quantum physics, the parameter $T$ should be related to $\hbar$ and the above expression should define for each value of the source parameter $J$ an element $f \in W({\R_+^{\rm max}})$ such that $Z(J)=\chi_T(f)$ for $\hbar=T$. Moreover, when the action has non-degenerate minima, the elements of $W({\R_+^{\rm max}})$ obtained in this manner have asymptotic expansions of the form
$$
f(T)=\chi_T(f)^T \sim \sum a_n T^n,
$$
where one sets $T=\hbar$. This property should be satisfied by all elements of $W({\R_+^{\rm max}})$ and is compatible with the fact that the ``numbers" which are obtained after quantization can often only be described as sums of formal perturbative series in powers of $\hbar$. 

\medskip

 In fact going back for a while to  our physics motivation, note  that at very high temperatures, such as those found in the interiors of stars, matter exists in a state far removed from the classical regime. Atoms are completely ionized, forming a plasma of free electrons and nuclei. While classical thermodynamics remains an essential framework, it becomes inadequate on its own: quantum mechanics, and in particular the \emph{Pauli exclusion principle}, must be taken into account.

\medskip

Electrons, as fermions, obey Fermi-Dirac statistics and are subject to the exclusion principle, which forbids two identical fermions from occupying the same quantum state. As density increases, the thermal  wavelength of particles becomes comparable to the interparticle spacing, signaling the breakdown of classical descriptions. In this regime, electrons form a \emph{degenerate Fermi gas}, whose pressure arises not from thermal motion but from quantum effects.
This \emph{degeneracy pressure}  plays a critical role in the structure of compact astrophysical objects. In white dwarfs, for instance, it is the degeneracy pressure of electrons that counterbalances gravitational collapse. In neutron stars, the analogous role is played by the degeneracy pressure of neutrons.

\medskip

Moreover, classical assumptions about phase space counting and indistinguishability fail in this regime. Maxwell-Boltzmann statistics must be replaced by Fermi-Dirac or Bose-Einstein statistics, depending on the particle type. This quantum modification is essential for accurately computing thermodynamic quantities such as pressure, entropy, and heat capacity under extreme conditions.
Thus, in the high-temperature and high-density environments of stellar interiors and remnants, quantum field theory and the exclusion principle are not optional refinements—they are central to the physical description!

\medskip
This justifies the transition, explained in this section,  from the mathematics of ${\R_+^{\rm max}}$, suitable for classical thermodynamics,  to the ring  $W({\R_+^{\rm max}})$,  which  points toward a field extension of $\mathbb{R}$ that would be the natural home for the ``values" of the many $\hbar$-dependent physical quantities arising in quantum field theory. This fits with the  understanding of renormalization from the Riemann-Hilbert correspondence and the cosmic Galois group discussed in Chapter \ref{Galois} and opens a largely uncharted field of investigation.

\medskip

We have thus reached  the following thought-provoking statement: while it is the predominance of thermodynamical entropy at very high temperature, where collisions create electron-positron pairs once $kT$ approaches $m_ec^2$ (about $6\times10^9$ K), which forces one to move from classical thermodynamics to quantum field theory, it is the Shannon entropy that provides the key tool, through the Witt construction in characteristic one, to reach the deformation of the ${\R_+^{\rm max}}$-algebra, suitable for the formalization of quantum field theory scalars.

 \section{Entropy, entanglement and the Witt construction}\label{secttensorwitt}

We end this chapter by showing how the Witt construction in characteristic one of the previous section reappears, unexpectedly, in the calculus of entangled states of several quantum systems, and how Shannon entropy governs both.

\medskip\noindent
\emph{Endomorphisms and the big Witt ring.}
A square matrix can be viewed in two ways. As an endomorphism $f$ of a vector space $E$ it is considered up to conjugation $f\mapsto PfP^{-1}$, and its natural invariant is the characteristic polynomial. As an array with two indices it is considered up to independent changes of basis on its rows and on its columns, $f\mapsto AfB^t$, and then the only invariant is its rank. The first point of view leads to a beautiful presentation of the big Witt ring, due to G. Almkvist\footnote{G.~Almkvist, {\em Endomorphisms of finitely generated projective modules over a commutative ring}, Ark. Mat. 11 (1973), 263-301, and {\em The Grothendieck ring of the category of endomorphisms}, J. Algebra 28 (1974), 375-388.}. For a commutative ring $A$ one considers the pairs $(E,f)$ of a finitely generated projective $A$-module $E$ and an endomorphism $f$ of $E$, with the operations
$$
(E_1,f_1)\oplus(E_2,f_2)=(E_1\oplus E_2,f_1\oplus f_2),\qquad (E_1,f_1)\otimes(E_2,f_2)=(E_1\otimes E_2,f_1\otimes f_2).
$$
They turn the Grothendieck group of these pairs into a ring, and one divides by the ideal generated by the pairs $(E,0)$. Almkvist's theorem states that the inverse characteristic polynomial
\begin{equation}\label{almkvist}
(E,f)\mapsto \det(1-tf)^{-1}=\exp\Big(\sum_{n\geq 1}\operatorname{Tr}(f^n)\,\frac{t^n}{n}\Big)\in 1+tA[[t]]
\end{equation}
is injective on the resulting ring $W_0(A)$, and identifies it with the rational functions in $1+tA[[t]]$. Direct sums become ordinary products of power series. Tensor products become a new product of power series, characterized by
$$
(1-at)^{-1}\ast(1-bt)^{-1}=(1-abt)^{-1},
$$
which is the multiplication of the big Witt ring $W(A)=1+tA[[t]]$. The traces $\operatorname{Tr}(f^n)$, called the ghost components, are ring homomorphisms to $A$: they add under direct sums and multiply under tensor products. Thus Almkvist's ring $W_0(A)$, a dense subring of the big Witt ring, classifies endomorphisms in the same way as K-theory classifies modules. The same multiplication appears, from a quite different point of view, in the ``eñe product'' of power series introduced by Pérez-Marco\footnote{R.~Pérez-Marco, {\em The eñe product over a commutative ring}, arXiv:1911.09140; D.~Barsky, R.~Pérez-Marco and J.-P.~Ramis, {\em A natural eñe product construction of the Big Witt ring}, arXiv:2606.01395.}, which acts directly on the zeros of functions and brings to the big Witt ring new formulas and a new analytic insight; that the eñe product of characteristic polynomials is the characteristic polynomial of the tensor product is made explicit, and extended to tensors, in a recent preprint of A.-A.~Le~Blanc\footnote{A.-A.~Le~Blanc, {\em The eñe product, the big Witt ring and the asymptotic spectrum of tensors}, preprint \texttt{hexagon:2612.01557v1}, December 2026. Antoine-Auguste Le Blanc is the name under which Sophie Germain corresponded with Lagrange and with Gauss.}. Almkvist's ring was used by Connes and Consani to relate the big Witt ring of an algebraic closure of $\F_p$ to the integral Bost-Connes system\footnote{A.~Connes and C.~Consani, {\em On the arithmetic of the BC-system}, J. Noncommut. Geom. 8 (2014), 873-945.}.

\medskip\noindent
\emph{Tensors with several parties.}
The second point of view, that of arrays with independent changes of basis, becomes far richer when there are more than two indices. A tensor with $k$ parties is an element $T$ of $V_1\otimes\cdots\otimes V_k$, for finite-dimensional vector spaces $V_j$. In the language of Section \ref{sectentang}, $T$ is a (non-normalized) pure state of a system shared by $k$ distant parties, the $j$-th of whom holds the factor $V_j$. Each party may act only on its own factor, and we write $T\leq U$ when $T=(A_1\otimes\cdots\otimes A_k)\,U$ for linear maps $A_j$, possibly between spaces of different dimensions. Since such local operations cannot create entanglement, $T\leq U$ means that $U$ is at least as entangled as $T$. A product state $v_1\otimes\cdots\otimes v_k$ is not entangled at all; the basic entangled states are the diagonals
$$
\Delta(r)=\sum_{j=1}^r e_j\otimes e_j\otimes\cdots\otimes e_j,
$$
in which all parties share one label taking $r$ values. For two parties $\Delta(2)$ is the Bell state of Section \ref{sectentang}, and for three parties it is the state $e_0\otimes e_0\otimes e_0+e_1\otimes e_1\otimes e_1$ of Greenberger, Horne and Zeilinger. Tensors up to mutual restriction form a semiring, the sum being the direct sum (the two arrays placed in disjoint blocks, for every party at once) and the product the tensor product (the two factors held by each party being grouped). This is exactly the structure of Almkvist's construction, with tensors in place of endomorphisms and restriction in place of isomorphism. Two integers measure a tensor against the diagonals: its rank, the least $r$ with $T\leq\Delta(r)$, and its subrank, the largest $r$ with $\Delta(r)\leq T$. For two parties both coincide with the rank of a matrix, and for these operations the entanglement of a bipartite state is measured by a single number, its Schmidt rank. For three or more parties they differ, and no complete invariant is known.

\medskip\noindent
\emph{The asymptotic spectrum.}
In his study of the complexity of matrix multiplication, Strassen\footnote{V.~Strassen, {\em The asymptotic spectrum of tensors}, J. Reine Angew. Math. 384 (1988), 102-152.} introduced characters which play for tensors the role of the ghost components. The asymptotic spectrum is the set of maps $F$ from tensors to nonnegative real numbers such that
$$
F(T\oplus U)=F(T)+F(U),\quad F(T\otimes U)=F(T)F(U),\quad F(\Delta(1))=1,\quad T\leq U\Rightarrow F(T)\leq F(U).
$$
The simplest examples are obtained by splitting the parties into two groups and taking the rank of the resulting matrix. Strassen's theorem states that these monotone characters decide every asymptotic question: the growth rates of the rank and of the subrank of the powers $T^{\otimes n}$ are the maximum and the minimum of $F(T)$ over the spectrum, and $U$ is asymptotically a restriction of $T$ if and only if $F(U)\leq F(T)$ for every $F$. Unlike the traces in \eqref{almkvist}, these characters take positive real values and respect an order; this is what will connect them with characteristic one.

\medskip\noindent
\emph{An example: sharing one bit among three parties.}
Entanglement is a resource. To share a Bell state between two distant laboratories one prepares a pair of entangled qubits in one of them and sends one qubit to the other, through an optical fiber for instance, and the effort grows with the distance. A label with $d$ values shared by two parties, the diagonal $\Delta(d)$ on two legs, is worth $\log_2 d$ Bell states, since $\Delta(2)^{\otimes n}=\Delta(2^n)$. A natural accounting therefore charges $\ell\log_2 d$ for such a label shared along a link of length $\ell$. Now place three laboratories $A,B,C$ at the vertices of an equilateral triangle of side one. They can build links between pairs of them, and each can act locally on what it holds, but they want an entanglement shared by all three at once: one bit common to the three parties, the state $\Delta(2)$ of Greenberger, Horne and Zeilinger. What is the cheapest network of links that produces it?

Two links suffice: if $A,B$ share a label $i$ and $B,C$ a label $j$, the party $B$ can apply the linear map sending $e_i\otimes e_j$ to $e_i$ if $i=j$ and to $0$ otherwise, which yields $\Delta(2)$ at cost $2$. Can one do better by using all three links and producing many copies at once? The tensor $\Delta(2)^{\otimes n}$ equals $\Delta(2^n)$. Grouping the factors at $A$ on one side and those at $B,C$ on the other gives a matrix of rank $2^n$. If the links $AB,BC,CA$ carry labels with $a,b,c$ values, the factor held by $A$ has dimension $ac$, so that $ac\geq 2^n$, and similarly $ab\geq 2^n$, $bc\geq 2^n$. Multiplying, one gets
$$
\log_2 a+\log_2 b+\log_2 c\geq \tfrac32 n,
$$
so that no network costs less than $3/2$ per shared bit.

This lower bound is attained asymptotically, and here arithmetic enters. Give the links $AB,BC,CA$ labels $i,j,k$ between $1$ and $3m$. Each party sees only its two labels, and must decide by itself which pairs to keep, in such a way that the triples $(i,j,k)$ surviving the three local tests all come from common labels, with no spurious triple. Let $\Sigma\subset\{1,\dots,m\}$, and let $B,C,A$ respectively keep only the pairs with $j-i\in\Sigma$, $k-j\in\Sigma$ and $(k-i)/2\in\Sigma$. The third number is the mean of the first two, so a surviving triple gives three elements of $\Sigma$ in arithmetic progression. If $\Sigma$ contains no nonconstant arithmetic progression of length three, the three numbers are equal to some $s\in\Sigma$ and $(i,j,k)=(i,i+s,i+2s)$. Each party then knows $(i,s)$ from its own pair, can impose $i\leq m$, and sends its surviving basis vector to $e_{(i,s)}$. This produces $\Delta(m|\Sigma|)$, that is $\log_2(m|\Sigma|)$ shared bits, at cost $3\log_2(3m)$. The question is thus how large a set without arithmetic progressions of length three can be. By a theorem of Roth\footnote{K.~F.~Roth, {\em On certain sets of integers}, J. London Math. Soc. 28 (1953), 104-109.} its size is $o(m)$, so that one never reaches $3/2$ exactly; but by a theorem of Behrend\footnote{F.~A.~Behrend, {\em On sets of integers which contain no three terms in arithmetical progression}, Proc. Natl. Acad. Sci. USA 32 (1946), 331-332. For this estimate and its history see M.~Elkin, {\em An improved construction of progression-free sets}, arXiv:0801.4310.} there are such sets of size at least $m\,e^{-c\sqrt{\log m}}$, that is $m^{1-o(1)}$, so that the cost per shared bit, $3\log_2(3m)/\log_2(m|\Sigma|)$, tends to $3/2$. The economics of entanglement in this simple network is thus governed by a classical question of additive number theory, and the same sets without arithmetic progressions are at the heart of the algorithms of Coppersmith and Winograd for fast matrix multiplication\footnote{D.~Coppersmith and S.~Winograd, {\em Matrix multiplication via arithmetic progressions}, J. Symbolic Comput. 9 (1990), 251-280.}.

The number $3/2$ is half the perimeter of the triangle. A recent theorem shows that this is no accident\footnote{OpenAI, {\em Euclidean geometry in the asymptotic spectrum of tensors}, OpenAI Math Release preprint, 2026, Theorems 1.1 and 5.3, \url{https://github.com/openai/math/blob/main/preprints/Euclidean-geometry-in-the-asymptotic-spectrum-of-tensors-November-24-2026/paper.pdf}.}: for parties placed at the points of a set $S$ in a Euclidean space, there is a coherent system of prices $H$ given by points $F_S$ of the asymptotic spectrum,
\begin{equation}\label{pricespectral}
H(T)=W(S)\log_2 F_S(T),
\end{equation}
for which a label with $q$ values shared by all the parties costs $W(S)\log_2 q$, where $W(S)$, the Gaussian mean width of $S$ normalized so that a segment has its own length,\endnote{For a finite set $S$ in a Euclidean space, put $W(S)=\sqrt{2\pi}\;\mathbb{E}\big(\max_{s\in S}\langle G,s\rangle\big)$, where $G$ is a random vector whose coordinates, in an orthonormal basis of a space containing $S$, are independent standard Gaussian variables; the value does not depend on the space chosen, nor on a translation of $S$. Since $-G$ has the same law as $G$, $W(S)$ is $\sqrt{2\pi}/2$ times the mean of the width $\max_s\langle G,s\rangle-\min_s\langle G,s\rangle$ of the projection of $S$ on the line of $G$: it is a mean width of $S$, the directions being weighted by the Gaussian law. For a segment of length $\ell$ one gets $\sqrt{2\pi}\,\ell\,\mathbb{E}(Z_+)=\ell$, where $Z$ is a standard Gaussian variable and $Z_+=\max(Z,0)$, since $\mathbb{E}(Z_+)=1/\sqrt{2\pi}$: this is the normalization. In the plane, the mean of the width of a convex polygon over all directions is its perimeter divided by $\pi$, a theorem of Cauchy, and the mean length of $G$ is $\sqrt{\pi/2}$, so that $W(S)$ is half the perimeter of the convex hull of $S$.} is half the perimeter for the vertices of a triangle.

\medskip\noindent
\emph{Prices and the Witt construction in characteristic one.}
Since $F_S$ adds under direct sums, the prices satisfy
$$
H(T\oplus U)=W(S)\log_2\big(2^{H(T)/W(S)}+2^{H(U)/W(S)}\big),\qquad H(T\otimes U)=H(T)+H(U).
$$
Put $x=2^{H(T)}$ and $y=2^{H(U)}$. The first rule becomes
$$
2^{H(T\oplus U)}=\big(x^{1/W(S)}+y^{1/W(S)}\big)^{W(S)},
$$
which is exactly the addition \eqref{entropyplusplus} of the Witt construction in characteristic one at the temperature $W(S)$, while the second rule is the ordinary product. In other words $T\mapsto 2^{H(T)}$ is a morphism from the semiring of tensors to the deformed semiring of the previous section, the temperature being the price of one bit shared by all the parties, and the spectral point $F_S$ is obtained by applying to $2^{H}$ the character $x\mapsto x^{1/W(S)}$ of the previous section at that temperature. As in \eqref{entropyplus}, the price of a direct sum lies between the larger of the two prices and that price increased by $W(S)$: the extra cost is that of one bit shared by everybody, which tells all the parties in which block they are. The entropy weights $w(\alpha)=\exp(S(\alpha))$ of the Witt construction thus measure, at each temperature, the cost of choosing among alternatives, and in the limit of zero temperature the price of a direct sum becomes the maximum of the prices, as in $\R_+^{\rm max}$.

\medskip\noindent
\emph{Why entropy.}
The same entropy appears when one counts words in tensor powers. Expanding $(Z+L)^{\otimes N}$, where $Z$ is an approximation of a target tensor and $L$ an error, one gets $\binom Nr$ terms with $r$ factors $L$, and by Stirling's formula
$$
\frac1N\log\binom Nr=S(r/N)+O\Big(\frac{\log N}{N}\Big).
$$
The proportions $r/N$ are frequencies in a word, and no randomness is assumed. Grouping the words of $(a_1+\cdots+a_d)^N$ by their frequencies gives in the same way the identity
$$
\log\Big(\sum_i a_i\Big)=\max_{p_i\geq 0,\ \sum p_i=1}\Big\{S(p_1,\dots,p_d)+\sum_i p_i\log a_i\Big\},\qquad S(p)=-\sum_i p_i\log p_i,
$$
which is \eqref{entropyplus} for $d$ terms: the multinomial coefficient contributes the entropy and each word contributes its weight. In the tensor calculus the entropy counts the words before one estimates their sizes; in the Witt construction it is the coefficient that restores the multiplicity lost when addition is replaced by the maximum. This is the combinatorial mechanism common to both. It is at work in the comparison theorem of arithmetic tensor geometry\footnote{OpenAI, {\em Arithmetic tensor geometry}, OpenAI Math Release preprint, 2026, Corollary 1.2 and \S\S5-8, \url{https://github.com/openai/math/blob/main/preprints/Arithmetic-tensor-geometry-December-11-2026/paper.pdf}. We follow the planar formulation of P.~Feng, {\em Arithmetic tensor geometry and the cost of sharing information}, arXiv:2612.21913, Theorem 4.1.}, which shows that the asymptotic cost $3/2$ of the triangle cannot be lowered even if one allows the produced tensor to differ from $\Delta(2)^{\otimes n}$ by an error which is small in the Euclidean norm plus an error which is divisible by a high power of $2$, the $2$-adic size; there, the entropy bound shows that the number of mixed words grows slower than any exponential when the proportion of errors tends to zero.

\medskip\noindent
\emph{Witt vectors of tensors.}
One can go one step further, as in the preprint of Le Blanc cited above, and assemble a sequence $F_1,F_2,\dots$ of points of the asymptotic spectrum into a single real Witt vector,
$$
\Phi(T)=\exp\Big(\sum_{n\geq 1}F_n(T)\,\frac{t^n}{n}\Big),\qquad \Phi(T\oplus U)=\Phi(T)\Phi(U),\quad \Phi(T\otimes U)=\Phi(T)\ast\Phi(U),
$$
in exact analogy with \eqref{almkvist}, the spectral points playing the role of the traces $\operatorname{Tr}(f^n)$. The essential difference appears at once. For the constant sequence $F_n=F$ one gets $\Phi(T)=(1-t)^{-F(T)}$, and the exponent $F(T)$ is in general not an integer: in the triangle above, a Bell state along one edge has $F_S=2^{2/3}$. Thus tensors leave the world of characteristic polynomials and rational functions, and real exponents, effective real dimensions, appear in their place, in harmony with the real temperatures of the Witt construction in characteristic one.

\newpage
\theendnotes
\setcounter{endnote}{0}

\chapter{The zeros of the Riemann zeta function}

\label{RH}

\begin{quotation}
\noindent {\it ``If I were to awaken after having slept for a thousand years, my first question would be: has the Riemann Hypothesis been proven?''}\\
―  David Hilbert, as reported\endnote{G.~P\'olya tells the story as hearsay, with five hundred years, in ``Some mathematicians I have known'', Amer.\ Math.\ Monthly 76 (1969), 746-753.}
\end{quotation}

\noindent On 20 November 2026, Levent Alp\"oge announced a proof of the Riemann hypothesis, found with the tremendous power of the Claude AI and written in the proof assistant Lean, so that one will not have to wait that long. The next day the Lean FRO and the Mathlib Initiative certified that both the statement and the proof are correct; what remains is to understand the new ideas of this proof.

In this chapter, after recalling the history of the Riemann zeta function, we focus on its zeros and on a way of reaching them which uses only finitely many terms of the Euler product, that is, only finitely many primes, and which Riemann himself could have designed: the Dirichlet principle applied to a quadratic form, the restriction of Weil's quadratic form to test functions supported in a finite interval. A general result of Connes and van Suijlekom shows that, when the ground state of this quadratic form is even and simple, all the zeros of its Mellin transform lie on the critical line\footnote{A.~Connes, W.~D.~van Suijlekom, {\it Quadratic forms, real zeros and echoes of the spectral action}, arXiv:2511.23257.}; the computations carried out show that these zeros approximate those of the Riemann zeta function with an astonishing precision, using only a small number of primes. We also describe the general form of Weil's quadratic form, which has essentially two sectors: a minuscule sector, formed of extremely small eigenvalues, and a sector based on the Sonin space. The minuscule sector is very well described by a comparison with the uncertainty operator, which belongs to information theory and to the work of Slepian and his collaborators. Along the way, the chapter dispels three common misconceptions:
\begin{enumerate}
    \item Contrary to common belief, it is not true that there exists  no simple  exact formula for the function $\pi(n)$, which counts the number of primes less than or equal to $n$.
    \item     The Riemann hypothesis (RH) is often mistakenly thought to be directly tied to the infinitude of primes and the infinite number of terms in the Euler product. However, there is a property $P(n)$ only involving the terms of the Euler product for primes $\leq n$ and whose validity for all $n$ is equivalent to RH.
    \item It is a misconception that one cannot study the zeros of the Riemann zeta function without directly involving this function in the analysis.
\end{enumerate}
Moreover, perhaps even more significant than resolving the Riemann hypothesis itself, the enigmatic space that mirrors the distribution of prime numbers is gradually becoming clear through two distinct developments:
\begin{itemize}
\item The zeros of the zeta function arise as an absorption spectrum for the scaling action of the group $\R_+^*$, which is interpreted as the action of the Frobenius automorphisms on the cohomology $H^1(X_\Q,\eta)$ of the  complement of the generic orbit $\eta$ in the scaling site $X_\Q$.
\item By turning the above absorption spectrum into an  emission spectrum, using  the Sonin spaces and the prolate operator, a spectral shape slowly emerges from the mist. 
\end{itemize}

More precisely, the chapter describes the form which Weil's positivity criterion takes when only finitely many primes are involved\footnote{R.~Andrews, A.~Connes, A.~La Gatta, {\it The uncertainty operator, the Weil ground state and the zeros of zeta: a numerical study and conditional positivity of the Weil quadratic form}, arXiv:2611.13129.}. For $\lambda>1$, the restriction $QW_\lambda$ of the Weil quadratic form to test functions with support in the interval $[\lambda^{-1},\lambda]$ involves only the primes $p\leq\lambda^2$ of the Euler product, and RH is equivalent to the positivity of $QW_\lambda$ for all $\lambda$. Applying the Dirichlet variational principle to $QW_\lambda$ yields a canonical finite-dimensional approximation whose ground state has a Mellin transform all of whose zeros are on the critical line, as soon as the lowest eigenvalue is simple and even. These zeros approximate those of the Riemann zeta function with a striking precision: for $\lambda^2=250$, which involves only the $53$ primes less than $250$, one reproduces the first thousand zeros of $\zeta$, each with more than $500$ correct decimal places. To understand this phenomenon one establishes a dictionary between the low-lying spectrum of $QW_\lambda$ and the spectrum of the time-frequency uncertainty operator, which is diagonalized by the prolate spheroidal wave functions. The picture which emerges, described in Section \ref{tworegimes}, is that of a direct sum: $QW_\lambda$ decomposes into a finite-dimensional part, of dimension $\sim 2\lambda^2$, very close to the radical of the global Weil quadratic form and whose minuscule eigenvalues are governed by those of the uncertainty operator, and an infinite-dimensional strictly positive part originating in the Sonin space. The upper bounds for the lowest minuscule eigenvalues, any fixed number of them, are proved for $\lambda$ large; the corresponding lower bounds, which imply RH, are at present supported by computations up to $\lambda^2=300$, where the smallest eigenvalue is of the order of $10^{-1618}$.

\section{A brief  history of the Riemann zeta function}

The zeta function of Riemann has a long history going back to Euler and even before. Perhaps the first insight, in an independent context,   into the nature of the values of the zeta function came in the 14th century through the work of  Nicole Oresme (c.\ 1320-1382), who showed that the {\it harmonic series }
$$ 1+\frac {1}{2}+ \frac {1}{3}+\frac {1}{4}+ \frac {1}{5}+\cdots $$
is divergent\endnote{\it{Oresme, Nicole (c.\ 1350),  Quaestiones super Geometriam Euclidis [Questions concerning Euclid's Geometry].}}.  This is particularly remarkable because  it came long before ideas of infinite series and their convergence or divergence were gradually understood and solidified within the corpus of mathematics. 
His argument, now quite well known and a classic,  was by grouping the terms of the series as
$$ 1+ \left(\frac {1}{2}\right) + \left(\frac {1}{3}+\frac {1}{4}\right)+ \left(\frac {1}{5}+   \frac {1}{6} +\frac {1}{7} + \frac {1}{8}\right) + \cdots, $$
  which shows that the partial sums, taken far enough,  are bigger than the partial sums of the divergent  series 
  $$ 1+\frac {1}{2}+ \frac {1}{2}+\frac {1}{2}+ \frac {1}{2}+\cdots. $$
  Using the  notation that was introduced much later by Riemann in his 1859 paper  for the series that defines the zeta function, namely 
  $$ \zeta (s) = 1+\frac {1}{2^s}+ \frac {1}{3^s}+\frac {1}{4^s}+ \frac {1}{5^s}+\cdots, $$
  the divergence of the harmonic series  amounts to the evaluation of $\zeta (s)$ at $s=1$,
  $$\zeta (1) =\infty.$$

  The  divergence was proved again, by another argument,   in the 17th century by the Italian mathematician  Pietro Mengoli (1626-1686).\endnote{Mengoli, Pietro (1650). ``Praefatio [Preface].'' Novae quadraturae arithmeticae, seu De additione fractionum [New arithmetic quadrature, or On the addition of fractions]. }
Mengoli  was  perhaps the first  who suggested finding the exact value of the series 
$$ \zeta (2) = 1+\frac {1}{2^2}+ \frac {1}{3^2}+\frac{1}{4^2}+ \frac{1}{5^2}+ \frac{1}{6^2}+\cdots. $$
The fact that the series defining $\zeta (s)$ is convergent for all real values $s>1$ must have been noticed by the late 17th century, for example by comparing the series with the convergent integral $\int_1^{\infty} \frac{dx}{x^s}.$ 
But asking for its exact value at $s=2$ was a big step forward. This problem created intense activity, and the question turned out to be a deep one whose solution had a lasting impact on the development of real and complex analysis and number theory. 

Among others,  the question attracted the attention of the Bernoulli brothers, Johann and Jakob, who were based in Basel, Switzerland.  So the problem came to be known as the {\it Basel problem}. Despite much effort by the Bernoulli brothers and others,  the Basel problem remained unsolved. Apart from its exact evaluation, even approximating the value of the series was a challenging problem since the series is only slowly convergent. For example, to sum the series to three decimal places one has to add one thousand terms of the series, and this was not so easy of course back then.  Here it should be mentioned that  the English mathematician John Wallis (1616-1703) in his 
book {\it Arithmetica Infinitorum},
published in 1656, gave the value of $\zeta (2)$ to three  decimal places as 1.645.\endnote{For the early history of the zeta function see: Raymond Ayoub, “Euler and the Zeta Function,” The American Mathematical Monthly, Vol. 81, No. 10 (December 1974), pp. 1067-1086.} Wallis also discovered  the infinite product formula for $\pi$
$$ \frac {\pi }{2}={\frac {2}{1}}\cdot {\frac {2}{3}}\cdot {\frac {4}{3}}\cdot {\frac {4}{5}}\cdot {\frac {6}{5}}\cdot {\frac {6}{7}}\cdots,$$
or, equivalently,  in the more suggestive form:
$$ \frac{2}{\pi} = \left(1-\frac{1}{4\cdot 1}\right)\left(1-\frac{1}{4 \cdot 4}\right)\left(1-\frac{1}{4\cdot 9}\right)\cdots. $$
Incidentally, the above formula also follows from Euler's infinite product formula for $ \frac{\sin(\pi x)}{\pi x}$  at $x=\frac{1}{2}$, which Euler used in his first exact calculation of $\zeta (2)$ in 1734 as we recall in the next section. It is possible that Wallis's formula inspired Euler's more general product formula for $\frac{\sin\pi x}{\pi x}$.

\section{Enter Euler}

\begin{figure}[H]
\begin{center}
\includegraphics[scale=0.3]{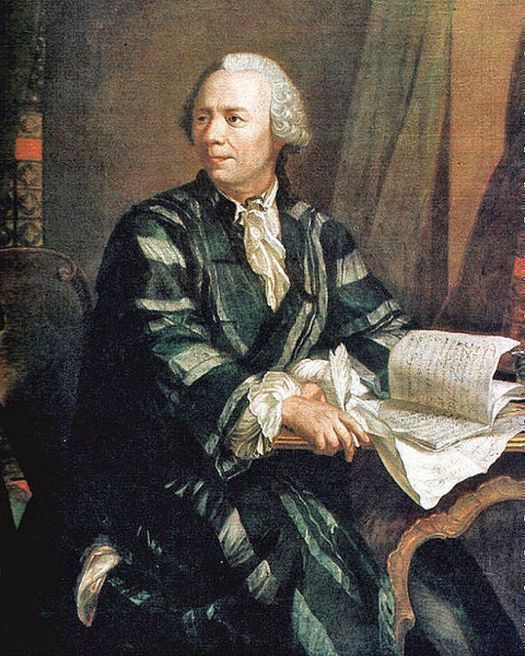}
\end{center}
\caption{Leonhard Euler (1707-1783) }
\end{figure}

The real history of the zeta function begins with Leonhard Euler in 1731. At the age of 24, this rising star of mathematics was based at the St.\ Petersburg Academy in Russia, actively conducting research across diverse areas of both applied and pure science. Through his close acquaintance with Johann Bernoulli and his sons Daniel and Nicolaus, and also with Goldbach, he became interested in the Basel problem, but he soon went far beyond it.

\medskip 

Euler defined the zeta function and carried out a detailed study of its properties over a long period of time in his career. The notation $\zeta(s)$ and the term zeta function came only later, with Riemann’s 1859 paper.

\medskip 

We can divide Euler's seminal contributions to the study of the zeta function  into three large categories: evaluation of zeta values, the Euler product formula for zeta and its arithmetical applications especially to the distribution of primes, and finally the functional equation for zeta. All three themes are still quite active today and form the core of analytic number theory and the theory of the zeta function. We should also add that Euler's study of the zeta function led him to introduce some major themes in analysis, like the summability theory of divergent series and approximation schemes like the Euler-Maclaurin summation formula for effective evaluation of zeta series. In  particular,  what is now called {\it Abel summation}  of divergent series was entirely defined and applied by Euler as one of his primary tools to give meaning to divergent series like 
   $$ 1^m-2^{m} + 3^{m}-4^{m}+ 5^{m} - 6^{m}+  7^{m}- 8^{m} + \text{etc.}$$
This was crucial in his formulation of the functional equation for zeta, as we shall see later in this section. So let us start with Euler's very first contribution to the study of the zeta function. 
 
\medskip 

   In his first paper on the subject of the Basel problem, written in 1731,\footnote{{\it De summatione innumerabilium progressionum (The summation of an innumerable progression).}} he gave  an approximate evaluation  of $\zeta (2)$ to six decimal places and gave  the value:
$$ \zeta (2) \approx 1.644934.$$
This was already a significant improvement over the three-decimal-place approximation by John Wallis.  This is quite remarkable given the fact that the series defining $\zeta (2)$ is only slowly convergent and a direct computation would require summing a million terms of the series! So how did Euler do it?  He did it by  finding a  remarkable relation between $\zeta (2)$ and a rapidly convergent series:
$$ \zeta (2) = (\log 2)^2 +  2\sum_{n=1}^{\infty} \frac{1}{n^2 2^n}.$$
Euler derived this identity by  introducing  the 
  {\it dilogarithm function} $\operatorname{Li}_2 (x)$  as 
$$ \operatorname{Li}_2 (x) =   \sum_{n=1}^{\infty} \frac{x^n}{n^2},$$
and proving the functional  equation\footnote{Differentiate both sides to check it.}
$$ \operatorname{Li}_2 (x) + \operatorname{Li}_2 (1 - x) = - \log x \log(1 -  x) + \operatorname{Li}_2(1).$$
By evaluating the functional equation  at $x =\frac{1}{2}$ one gets the desired identity for $\zeta (2)$ 
since clearly $\operatorname{Li}_2 (1) =\zeta (2)$. 
 
\medskip 
   But Euler was interested in calculating  $\zeta (n)$ for all integers $n\geq 2$ to high precision and, for this, no relation with the dilogarithm or other quickly convergent series was in sight. It was in attempting to solve this problem that  Euler developed the Euler-Maclaurin summation formula in 1732. This is a very general method to approximate values of series by integrals.  He gave the full details with many calculations in his 1735 paper {\it Inventio summae cuiusque seriei ex dato termino generali}\footnote{{\it Finding the sum of any series from a given general term}. Commentarii academiae scientiarum Petropolitanae 8 (1741), 9-22.}.   For a smooth function $f$ and integers $a<b,$ the  Euler-Maclaurin summation formula reads as
\begin{equation*}
\sum_{k = a}^b f(k) = \int_a^b f(x)\, dx + \frac{f(b) + f(a)}{2} + \sum_{k = 2}^m \frac{B_k}{k!} (f^{(k - 1)}(b) -  f^{(k - 1)}(a)) + R_m,
\end{equation*}
where $B_0 = 1, B_1 = -\frac12, B_2 = \frac{1}{6}, B_{2i + 1} = 0, \ i = 1, 2, \ldots $ are the Bernoulli numbers and $R_m$ is a remainder term. It should be noted that the series on the right-hand side is typically divergent. 
 
 In particular, by adding the first 10 terms of the series and the tail given by the above formula for the function $f(x) =\frac{1}{x^2}$,  he evaluated $\zeta (2)$ to a stunning 20  decimal places and gave the value
  $$ \zeta (2) \approx 1.64493406684822643647.$$
In the same paper he also gave decimal expansions of $\zeta (3)$ and $\zeta (4)$ to 15 and 16 decimal places:\footnote{The value of $\zeta(4)$ that Euler printed is right to 12 decimal places; the true value is $\zeta(4)=1.0823232337111381\ldots$}
$$ \zeta (3)  \approx 1.  202056903159594,$$
$$ \zeta (4) \approx 1. 0823232337110824.$$
 Using the Euler-Maclaurin summation formula, Euler computed the values of $\zeta (n)$ for integers $n$ up to 16.\footnote{{\it Institutiones calculi differentialis} (1755), \S 151.} But this did not satisfy him and he kept looking for exact evaluation of zeta values. 
 Then,  suddenly,  in 1734 he had an amazing insight, which he announced as follows in the paper introduced below:  
\begin{quote}{\it ``I have recently found, quite unexpectedly, an elegant expression for the
sum of this series $ 1 + \frac{1}{4}+ \frac{1}{9} +\frac{1}{16} +\text{etc.},$ which depends on the quadrature of
the circle, so that if the true sum of this series is obtained, from it at once the
quadrature of the circle follows."}
\end{quote}
 He was in fact able to give the exact evaluation of $\zeta (2), \zeta(4), \ldots, \zeta (12)$ in terms of even powers of $\pi$. His results appeared in his 1735 paper   {\it De summis serierum reciprocarum}\footnote{Commentarii academiae scientiarum Petropolitanae 7 (1740), 123-134.}.  
  Here is the  opening of this paper: 
  \begin{quote}{\it ``So much work has been done on the series [$\zeta (n)$]  that it seems hardly likely that anything new about them may still turn up.... I, too, in spite of repeated efforts, could achieve nothing more than approximate values for their sums [...] Now, however, quite unexpectedly, I have found an elegant formula for [$\zeta (2)$], depending on the quadrature of a circle."} 
\end{quote}

To evaluate $\zeta (2)$ Euler envisaged $ \sin x$ as a polynomial of {\it infinite degree} and applied the known rules relating roots and coefficients of a polynomial to infinite-degree polynomials!  To be more precise, for a polynomial with constant term 1, there are the following well-known relations between its roots $\frac{1}{\alpha}, \frac{1}{\beta}, \frac{1}{\gamma}, \ldots$,  and the coefficients of the polynomial. That is,   if
$$ 1- Ax +Bx^2 -Cx^3 + \cdots  = (1- \alpha x)  (1- \beta x) (1- \gamma x)\cdots,$$ 
then
$$ A = \alpha + \beta +\gamma +\cdots,$$
$$ B= \alpha \beta + \alpha \gamma + \beta \gamma +\cdots,$$
$$ C= \alpha \beta \gamma + \cdots.$$
 Newton's relations, the first two of which appear below, allow us to write the power sums in terms of $A, B, C, \ldots$: 
 $$ \alpha^2 + \beta^2 +\gamma^2 +\cdots = A^2- 2 B, $$
 $$ \alpha^3 + \beta^3 +\gamma^3 +\cdots = A^3- 3 AB +3 C. $$

   The roots of $\frac{\sin x}{x} $ are $n \pi,$ where $n$ is a non-zero integer. So Euler  argued that there should be an infinite product decomposition of $\frac{\sin x}{x} $  in the form  
\begin{eqnarray}  \label{EulerSin}
 \frac{\sin x}{x}   =  \prod_{n=1}^{\infty} \left(1- \frac{x^2}{\pi^2 n^2}\right). 
\end{eqnarray}
He also knew the power series expansion of  $\frac{\sin x}{x}$, using which he wrote
$$ 1-\frac{1}{3!} x^2 + \frac{1}{5!} x^4 -\frac{1}{7!} x^6 + \cdots =\prod_{n=1}^{\infty} \left(1- \frac{x^2}{\pi^2 n^2}\right).$$
Now Euler did not give a proof and his heuristic argument was surely insufficient, but amazingly the formula is actually correct. 
The point is that the infinite product expansion of an entire function is only partially determined by the knowledge of its roots, and Euler was in deep waters here, but his intuition based on numerical evidence guided him safely.  
The rest of Euler's arguments are totally fine as we briefly sketch now. 
Comparing the power series expansion of $\frac{\sin x}{x}$ with the infinite product expansion and  by analogy with  polynomials,   he derived the amazing formula: 
$$ 1 + \frac{1}{4}+ \frac{1}{9} +\frac{1}{16} +\text{etc.} = \frac{\pi^2}{6}.$$
 Now of course Euler knew full well how to express power sums in terms of coefficients, so he calculated $\zeta (4), \zeta (6)$ all the way up to $\zeta (12)$ in his paper and gave the following  values:  
$$ \zeta (4)=1+{\frac {1}{2^{4}}}+{\frac {1}{3^{4}}}+\cdots ={\frac {\pi ^{4}}{90}},$$
$$ \zeta (6)=1+{\frac {1}{2^{6}}}+{\frac {1}{3^{6}}}+\cdots ={\frac {\pi ^{6}}{945}},$$
$$ \zeta (8)=1+{\frac {1}{2^{8}}}+{\frac {1}{3^{8}}}+\cdots ={\frac {\pi ^{8}}{9450}},$$
$$ \zeta (10)=1+{\frac {1}{2^{10}}}+{\frac {1}{3^{10}}}+\cdots ={\frac {\pi ^{10}}{93555}},$$
 $$\zeta (12)=1+{\frac {1}{2^{12}}}+{\frac {1}{3^{12}}}+\cdots ={\frac {691\pi ^{12}}{638512875}}.$$

Euler's method easily implies that for all $n\geq 1$,   $\zeta (2n)= C_{2n} \pi^{2n}$ for a rational constant $C_{2n}$. But the general form and the nature of this constant remained a mystery until Euler found a totally different method to compute $\zeta (2n)$ in closed form for all values of the natural number $n$ in terms of Bernoulli numbers $B_{2n}$. Let us first define the Bernoulli numbers $B_n$  using  the  Taylor series expansion
$$ \frac{x}{e^x -1} = \sum_{n=0}^{\infty} B_n \frac{x^n}{n!}.$$
It is easy to see that $B_0=1, B_1= -\frac{1}{2}$ and $B_{2k+1}=0$ for all $k\geq 1$. Now by taking the logarithmic  derivative of $\sin x$ and using the formula
 \eqref{EulerSin},  Euler got his {\it cotangent series} 
\begin{eqnarray} \label{EulerCot1} \pi  x \cot \pi x= 1  + 2 x^2 \sum_{n= 1}^{\infty} \frac{1}{x^2-n^2} = 1 - 2  \sum_{n= 1}^{\infty} \zeta (2n) x^{2n}.
\end{eqnarray}
For the left-hand side, he used his complex exponential expression for trigonometric functions to write 
$$ \pi \cot \pi x = \pi i  \frac{e^{i \pi x} +e^{- i \pi x}}{e^{i \pi x} - e^{- i \pi x}} = \pi i \left(1+ \frac{2}{e^{2\pi i x} -1}\right),$$ 
from which he calculated the Taylor expansion 
\begin{eqnarray}\label{EulerCot2} \pi x \cot \pi x = i\pi x + \sum_{n=0}^{\infty} \frac{B_n}{n!} (2 \pi i x)^n.
\end{eqnarray}
Now comparing \eqref{EulerCot1} and \eqref{EulerCot2}, Euler  obtained his formula for $\zeta (2n)$ in terms of Bernoulli numbers as  
 $$\zeta (2n) = (-1)^{n+1} \frac{B_{2n}2^{2n-1} \pi^{2n}}{(2n)!}, \quad \quad n=1, 2, 3, \ldots. $$
 
 Over his long and amazingly prolific mathematical career, Euler tried very hard to calculate $\zeta (3), \zeta (5), $ etc. in terms of known constants, but he did not succeed, as no one did after him.  In fact, up to the present time we have only the slightest knowledge of zeta values at odd integers, with the exception of the work of Roger Ap\'ery on the irrationality of $\zeta(3)$\endnote{In 1978, the French mathematician Roger Apéry surprised the mathematical community by proving that the value of the Riemann zeta function at 3, 
\[
\zeta(3) = \sum_{n=1}^\infty \frac{1}{n^3},
\]
is \emph{irrational}. This result, now known as \emph{Apéry's theorem}, resolved a long-standing open problem and was remarkable for the unexpected method of proof. Apéry constructed rapidly converging sequences of rational approximations to $\zeta(3)$, defined by specific recurrence relations with integer coefficients, and showed that their convergence was too fast to be explained if $\zeta(3)$ were rational. His proof, relying on intricate combinatorial identities and analytic techniques, opened new directions in transcendental number theory. While the original argument left many details unexplained, it has since inspired deep connections with modular forms, algebraic geometry, and multiple zeta values. It is still not known  whether  $\zeta(3)$ is a transcendental number or not. }, of Tanguy Rivoal's proof (2000) that infinitely many of the values $\zeta(2k+1)$ are irrational, and of Wadim Zudilin's (2001) that at least one of $\zeta(5)$, $\zeta(7)$, $\zeta(9)$, $\zeta(11)$ is irrational. In September 2026, Aabir Fauzan announced a proof that $\zeta(5)$
is irrational.\footnote{A.~Fauzan, \emph{$\zeta(5)$ is irrational},
preprint, 17 September 2026, Zenodo,
doi:10.5281/zenodo.22826419.}
The argument uses Hankel determinants and arithmetic estimates;
a version has since been formalized in Lean. If confirmed, this would be the first irrationality proof for an individual odd zeta value since Ap\'ery's theorem for $\zeta(3)$.

\medskip

Euler made many other contributions, including exact evaluations of special values of certain $L$-functions some of which were later motivated by his discovery of the connection between the zeta function and arithmetic,  a connection that we shall briefly explain next.

\begin{figure}[H]
\begin{center}
\includegraphics[scale=0.5]{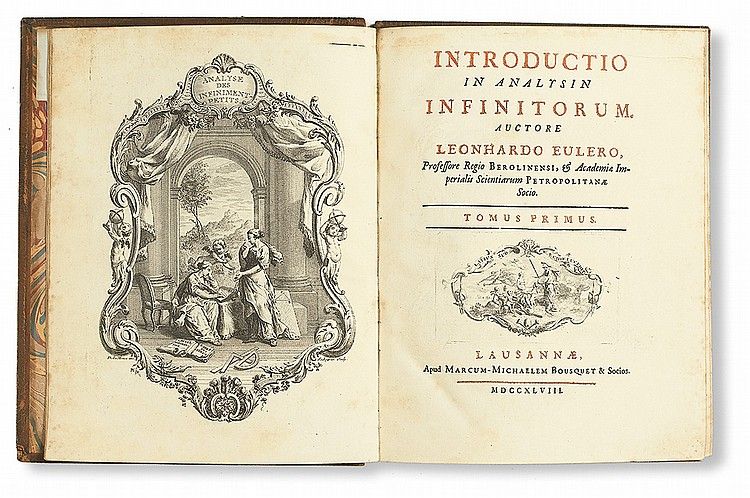}\\
\end{center}
\caption{The title page of Leonhard Euler's {\it Introductio in Analysin Infinitorum},  vol.\,I, one of the most influential mathematical texts of all time, published in 1748. }
\end{figure}

  Without  the {\it Euler product formula},  the zeta function and Euler's evaluation of  $\zeta (2n)$ would have remained a mathematical curiosity and a chapter in analysis. The product formula was the first, and perhaps the most important,  hint that there is a deep connection between arithmetic,  in particular the distribution of primes,  and the zeta function.  The product formula relates the multiplicative and additive properties of natural numbers and can arguably be considered as the first result of analytic number theory. This result first appeared in a communication of Euler entitled {\it Variae observationes circa series infinitas} (St.\ Petersburg Academy, 1737) in the form:
  
\medskip 

  {\bf Theorem.} {\it The expression formed from the sequence of prime numbers
$$\frac{2^n\cdot 3^n\cdot 5^n\cdot 7^n\cdot {11}^n\cdots }{(2^n-1)(3^n-1)(5^n-1)(7^n-1)({11}^n-1)\cdots}$$
has the same value as the sum of the series
$$ 1+ \frac{1}{2^n}+ \frac{1}{3^n}+ \frac{1}{4^n}+ \frac{1}{5^n}+ \frac{1}{6^n}+ \frac{1}{7^n}+\cdots.$$}

\medskip 

This is of course the {\it Euler product formula}  for $s=n \geq 2$ an integer, the general form of which is 
 \begin{equation}\label{eulerproduct}
 	\sum_{n}^{} \frac{1}{n^s} = \prod_p (1- p^{-s})^{-1},
 \end{equation}
  where the summation is over the set of positive integers and the product is over all primes. Both sides are easily seen to be convergent for $s>1$ and the equality can be proved using the fact that any integer has an essentially unique decomposition into primes.

  \medskip 
  
 From his product formula, Euler noticed that he could  prove much more than the infinitude of primes. This appeared in the very last theorem of his paper, which we quote now:
  
\medskip 

 {\bf Theorem.} {\it The sum of the reciprocals of the prime numbers
$$ \frac{1}{2} +\frac{1}{3} +\frac{1}{5} +\frac{1}{7} +\frac{1}{11} +\frac{1}{13} + \cdots$$
is infinitely great but is infinitely times less than the sum of the harmonic series
$$ 1+ \frac{1}{2} +\frac{1}{3} +\frac{1}{4} +\frac{1}{5} + \cdots.$$
And the sum of the former is as the logarithm of the sum of the latter.}

\medskip 

Thus Euler claimed  that not only are there infinitely many primes, but there are in fact so many that the  sum of reciprocals of primes diverges.  That is, 
  $$ \sum \frac{1}{p} = \infty,$$
  and moreover  it diverges like  $\log \log x$. The last line in Euler's paper is 
  $$ \sum \frac{1}{p} = \log \log \infty, $$
 by  which he perhaps meant 
 $$ \sum_{p<N} \frac{1}{p} = \log \log N + O(1).$$
 This  implies the more suggestive asymptotic relation
 \begin{eqnarray}   \sum_{p<x} \frac{1}{p} \sim  \log \log x,  \quad \quad x \to \infty. \label{EulerLogLog}
\end{eqnarray}
 Euler's proof of the first two statements in his above theorem is correct, but to prove the last claim one needs to know a bit more about the behavior of zeta near $s=1$.  That is, 
   $$ \lim_{s \to 1} (s-1) \zeta (s)=1. $$ 
   Proving this using the Euler-Maclaurin summation formula was certainly within Euler's reach. This limit gives the last claim as $s\to1^+$, in the form $\sum_p p^{-s}=\log\frac{1}{s-1}+O(1)$; the passage to partial sums needs a further argument, given by Mertens in 1874.
   Incidentally, if we  write 
   $$\log \log x = \int_e^x \frac{dt}{t \log t}, $$
    then \eqref{EulerLogLog} suggests  that  the density of primes at $t$ is close to  $\frac{1}{\log t}$. This in turn suggests that 
    $$ \pi (x) \sim \int_{e}^x \frac{dt}{\log t}, \quad x\to \infty,$$
    where $\pi (x)$ is the prime counting function. The integral on the right differs by a constant from the logarithmic integral $\operatorname{Li}(x)$. This is of course an instance of the famous {\it prime number theorem}, which was conjectured by Gauss and others based on numerical evidence on primes and was only proved at the end of the 19th century, almost 160 years after Euler. 
    To summarize, the  
    Euler product formula convincingly shows that there is a deep link between the zeta function and the distribution of primes. 

\medskip

 Now let us turn to the last major theme introduced by Euler into the study of the zeta function, that is, the functional equation for zeta. 
  No discussion of Euler's work on the zeta function would be complete without mentioning his amazing result,    the {\it functional equation} for zeta. This work of Euler anticipated Riemann's work on the functional equation by 110 years and appeared in the  paper {\it Remarques sur un beau rapport entre les s\'{e}ries des puissances tant directes que r\'{e}ciproques}\footnote{{\it Remarks on a beautiful relation between direct as well as reciprocal power series.}}  that he wrote in 1749  but  that was published much later in 1768 in M\'emoires de l'acad\'emie des sciences de
Berlin 17, 1768, pp. 83-106. Euler's functional equation took the form
  $$ \frac{1-2^{n-1} + 3^{n-1}-4^{n-1}+ 5^{n-1}- \cdots }{1-\frac{1}{2^n} +\frac{1}{3^n} -\frac{1}{4^n} + \frac{1}{5^n}- \cdots }
  = \frac{- (n-1)!   (2^n-1)}{  (2^{n-1}-1) \pi^n} \cos\frac{n\pi}{2},$$
which can be written as 
  $$\frac{\eta(1-n)}{\eta (n)}= \frac{- \Gamma (n) (2^n-1)}{  (2^{n-1}-1) \pi^n} \cos\frac{n\pi}{2},$$
where 
$$ \eta (s): = \sum_{n=1}^{\infty} \frac{(-1)^{n+1}}{n^s}= (1- 2^{1-s}) \zeta (s).$$
Simple manipulations show that Euler's  functional equation is indeed equivalent  to Riemann's functional equation for zeta, 
$$ \zeta (1-s) = 2 (2 \pi) ^{-s} \cos \left(\frac{\pi s}{2}\right) \Gamma (s) \zeta (s),$$ 
for $s=n,$ an integer. But there are some subtle differences that we shall try to explain next. The reason Euler preferred to work with the alternating zeta function, that is, the eta function above, as opposed to the zeta function itself,  was that $\eta (s)$ is convergent for $s>0$ and,   even more importantly,  it behaves better under Abel summation. 

\medskip 

  Euler first checked his functional equation for  $n \geq 2$  an integer. For this, he used his famous evaluation of $\zeta (2n)$, but he also had to give a meaning to the divergent series 
  $$ 1-2^{n-1}+3^{n-1}-4^{n-1}+ 5^{n-1}-\cdots. $$
  For the latter, he introduced two methods,  Abel summation and Euler-Maclaurin summation. 
  He then checked  his functional equation for the remaining  $n=1, 0, -1, -2, \ldots$. 
He also checked it for $n=\frac12$, and numerically for $n=\frac32$. For other rational numbers and for irrational
values of $n$ he conjectured that the functional equation should be true as well: 

\begin{quote}
{\it ``There should not be any further doubt about our conjecture, having verified it not only for all the cases where the variable n is an integer, be it n is positive, or n is negative, but also for the case n = 1/2. For the other cases involving fractional numbers, that we would like to use instead of n, we cannot claim a particular proof, considering that no one has yet discovered a correct method to determine  the  sum of a  series
$$1-2^n +3^n -4^n +5^n  - \cdots $$ 
when the variable n is a fraction. In these cases it is necessary to be satisfied with numerical approximations: however, we will see that our conjecture remains true.''}\\
---Leonhard Euler
\end{quote}

  Euler arrived at his functional equation 110 years before Riemann's complete proof. Before we discuss Riemann's work,  a few words about the meaning of  Euler's functional equation are in order. It involves a summation technique for divergent series that was originally developed by Euler and was one of his principal tools in giving meaning to divergent series like $\zeta (-n)$ or $\eta (-n)$. Euler was interested in giving a meaning to $\zeta (s)$ for  $s =-n$, a negative integer. 
Here are  the first two paragraphs from Euler's amazing paper:
 
 \begin{quote}
 {\it ``1. The relation, which I intend to develop here, concerns the sums of these two general infinite series:
$$ 1^m-2^{m} + 3^{m}-4^{m}+ 5^{m} - 6^{m}+  7^{m}- 8^{m} + \text{etc.}$$
$$ \frac{1}{1^n}-\frac{1}{2^n} +\frac{1}{3^n} -\frac{1}{4^n} + \frac{1}{5^n} -\frac{1}{6^n}+\frac{1}{7^n} -\frac{1}{8^n} +\text{etc.}$$
The first contains all the positive powers of the natural numbers of a variable m, and the
other negative or reciprocal powers of the same natural numbers, of a variable n, while
alternating the signs of the terms of both series. My principal goal is to show that though
these two series are entirely different, their sums have a very beautiful relationship
between them. If we know the sum of one of these two series, we might deduce the sum
of the other series. I will show that by knowing the sum of the first series, for a variable
m, we can almost always determine the sum of the other series for the variable $n = m + 1.$
It seems important to remark that while I only demonstrate this relation for certain special
cases, my argument is carried to such a degree of certainty that the reader will conclude it
very rigorously shown.

2. For the series of the first type, since the terms become increasingly large,
it is quite true that we could not create a correct idea of their sum, if we
understand by the sum, a value, that we all the more approach the more
we add terms to the series. Thus, when it is said that the sum of this series $1-2+3-4+5-6$
etc. is 1/4, that must appear paradoxical. For by adding 100 terms of this series, we get
$-50$, however, the sum of 101 terms gives +51, which is quite different from 1/4 and
becomes still greater when one increases the number of terms. But I have already noticed
at a previous time, that it is necessary to give to the word sum a more extended meaning.
We understand the sum to be the numerical value, or analytical relationship which is
arrived at according to principles of analysis, that generate the same series for which we
seek the sum. After having established this relationship, it is no more doubtful that the
sum of this series $1-2+3-4+5 + \text{etc.}$ is 1/4; since it arises from the expansion of the
formula $ \frac{1}{(1+1)^2}$,  whose value is incontestably 1/4. The idea becomes clearer by
considering the general series:
$$ 1-2x +3x^2 -4x^3+ 5x^4 -6x^5+ \text{etc.}$$
that arises while expanding the expression  $\frac{1}{(1+x)^2}$,
 which this series is
indeed equal to after we set x=1.

 [...]

10. [...] For this reason I
venture to propose the following conjecture, that for any variable n, the following
equation is always valid:
 $$ \frac{1-2^{n-1} + 3^{n-1}-4^{n-1}+ 5^{n-1}- \cdots }{1-\frac{1}{2^n} +\frac{1}{3^n} -\frac{1}{4^n} + \frac{1}{5^n}- \cdots }
  = \frac{- (n-1)!   (2^n-1)}{  (2^{n-1}-1) \pi^n} \cos\frac{n\pi}{2}. $$

 This conjecture will undoubtedly stand out as bold, but since it has been shown to be true
for the case where n is a positive integer larger than one, I shall next prove this
relation for the case n = 1, and then for n = 0. After that I will show, that if this conjecture
is proved for the cases where n is a positive integer, it will also be true when n is a
negative integer. Finally I will demonstrate some cases where we give to n a fractional
value." }
\end{quote}

Before we finish our short introduction to Euler's work on the zeta function, and as our final note on Euler, let us see how  Euler postulated his philosophy of divergent series.  In this way, he anticipated the summability theories of divergent series and asymptotic expansions that were finally understood many years later by Ces\`{a}ro, Borel, Poincar\'e, Banach, Hardy, and many others. 

\vskip 
0.5cm
\begin{quote} {\it  ``I believe that every series should be assigned a certain value.
However, to account for all the difficulties that have been pointed
out in this connection, this value should not be denoted by the name
sum, because usually this word is connected with the notion that a
sum has been obtained by a real summation: this idea however is
not applicable to `seriebus divergentibus.'\,''}\\
---Leonhard Euler
\end{quote}

\section{Riemann's paper of 1859}

\begin{quote}
 {\it ``I believe that I can best convey my thanks for the honour which the
Academy has to some degree conferred on me, through my admission as one
of its correspondents, if I speedily make use of the permission thereby received
to communicate an investigation into the accumulation of the prime numbers;
a topic which perhaps seems not wholly unworthy of such a communication,
given the interest which Gauss and Dirichlet have themselves shown in it
over a lengthy period."}\\
---Bernhard Riemann\footnote{This is the first paragraph, in the translation by D. R. Wilkins (1998), of Riemann's 1859 paper  
{\it \"Uber die Anzahl der Primzahlen unter einer gegebenen Gr\"osse.} Monatsberichte der Berliner Akademie. In Gesammelte Werke, Teubner, Leipzig (1892), reprinted by Dover, New York (1953).}
\end{quote}

Bernhard Riemann's celebrated 1859 article    {\it \"Uber die Anzahl der Primzahlen unter einer gegebenen Gr\"osse,}\footnote{ On the number of primes below a given magnitude.} like almost all of his mathematical papers,  brought a sea change to its subject of study, in this case analytic number theory and the question of the distribution of primes. The latter question has fascinated mathematicians for a long time, starting with the celebrated theorem of  Euclid on the infinitude of primes. Other milestones in this  (still unfinished)  saga of primes,  up to the time of Riemann,  were:  Euler's analytic proof of the infinitude of primes using his zeta function and the so-called Euler product formula;  Dirichlet's theorem of 1837 on primes in arithmetic progressions; and a conjectural form of the asymptotic distribution of primes due to Legendre and Gauss to the effect that
$$ \pi (x) \sim \int_{2}^x \frac{dt}{\log t} \sim \frac{x}{\log x}, \quad \quad x\to \infty.$$
Here  the {\it prime counting function} $\pi (x)$ is defined as
$$ \pi (x) = \# \{p \leq x\}. $$
It counts the number of primes less than or equal to a given number $x$ and is the central object of interest in the study of the distribution of primes and in Riemann's paper. It is a step function with jump discontinuities exactly at the prime numbers.

\begin{figure}[H]
\begin{center}
\includegraphics[scale=0.8]{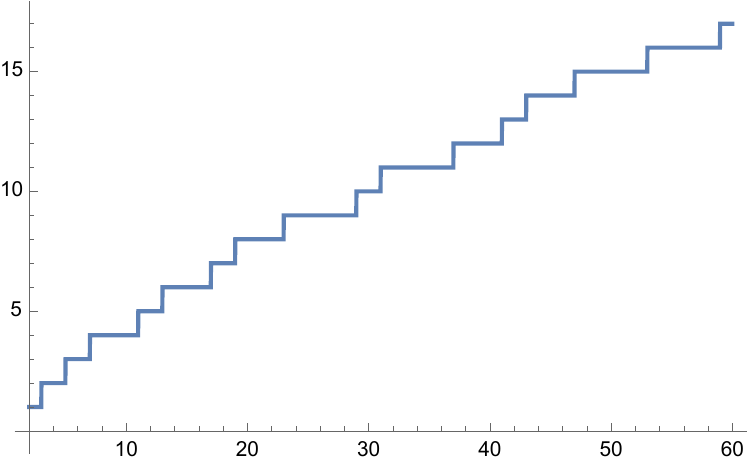}
\end{center}
\caption{The values of $\pi (x)$  for $x\leq 60$. }
\end{figure}

       In this regard, Pafnuty  Chebyshev  proved in 1852   that the number $\pi(x)$ of primes less than or equal to $x$ fulfills, for $x$ large enough,
    $$A \frac{x}{\log (x)}<\pi(x)<\frac{6 A}{5} \frac{x}{\log (x)}, \ \ \  A \approx 0.92129,$$  which allowed him to prove the convergence of the series  over the  primes $p$, $$\frac{1}{2 \log 2}+\frac{1}{3 \log 3}+\frac{1}{5 \log 5}+\frac{1}{7 \log 7}+\ldots.$$
    He introduced two key counting functions $\vartheta$ and $\psi$, given as the sums 
    $$
    \vartheta(x):=\sum_{p\leq x} \log p, \  \  \psi(x):=\vartheta(x)+\vartheta(x^{1/2})+\vartheta(x^{1/3})+\ldots,
    $$
    proved the  identity 
    $$
    \sum_1^x \psi(x/n)=\log(y!),$$
 where $y= \text{IntegerPart}[x],$
    and then used Stirling's formula to get the asymptotic expansion of this sum.\newline
     The fact that the asymptotic relation $\pi(x) \sim x / \log x$ is equivalent to $\vartheta(x) \sim x$ was surely known to Chebyshev and was part of the math folklore  at that time. Chebyshev  had already shown, in 1848, that
 if the limit
$$ \lim_{x \to \infty} \pi (x) /(x/\log x)$$
exists at all, then it is necessarily equal to one.
The prime number theorem was finally proved, in the form $\vartheta(x) \sim x$, independently by Jacques Hadamard and Charles Jean de la Vall\'{e}e Poussin in 1896 using ideas that originated in  Bernhard Riemann's 1859 paper and some deep new results of complex analysis that were established by Hadamard around 1890.

   As we saw previously, Euler introduced the zeta function $\zeta (s)$ first for integer values of $s\geq 2$  and then for all integers except 1,  using regularization methods that he invented for this purpose. He also considered $\zeta (s)$ for rational values of $s$ and certainly for real $s\geq 1$. Among other things, he showed that the so-called Euler product formula not only  shows that there are infinitely many primes,   but  also proves the stronger statement that the sum of reciprocals of primes is infinite. That is, 
$$ \sum \frac{1}{p} = \infty.$$
For this proof the divergence of the series defining the zeta function at $s= 1$ is essential.   This idea was picked up by Dirichlet. One of the great milestones in analytic number theory is {\it Dirichlet's theorem on primes in arithmetic progressions}, proven in 1837. It asserts that for any pair of coprime positive integers \( a \) and \( q \), the arithmetic progression \( a, a+q, a+2q, \ldots \) contains infinitely many prime numbers. This groundbreaking result introduced deep analytic methods into number theory and extended the ideas of Euler’s analytic proof of the infinitude of primes. To prove it, Dirichlet introduced what are now known as {\it Dirichlet \( L \)-series}, defined for a Dirichlet character \( \chi \) modulo \( q \) by the series
\[
L(s, \chi) = \sum_{n=1}^\infty \frac{\chi(n)}{n^s}, \quad \text{Re}(s) > 1.
\]

Dirichlet showed that these series admit an Euler product representation and that their analytic properties encode arithmetic information about primes in residue classes modulo \( q \). Crucially, he proved that for the \emph{principal character} \( \chi_0 \), \( L(s, \chi_0) \) has a simple pole at \( s=1 \), while for \emph{non-principal characters}, \( L(s, \chi) \) remains {\it finite and non-vanishing at \( s=1 \)}. This property allowed Dirichlet to isolate the contribution of each residue class prime to \( q \) and establish that no such class could fail to contain infinitely many primes.

\begin{figure}[H]
\begin{center}
\includegraphics[scale=1]{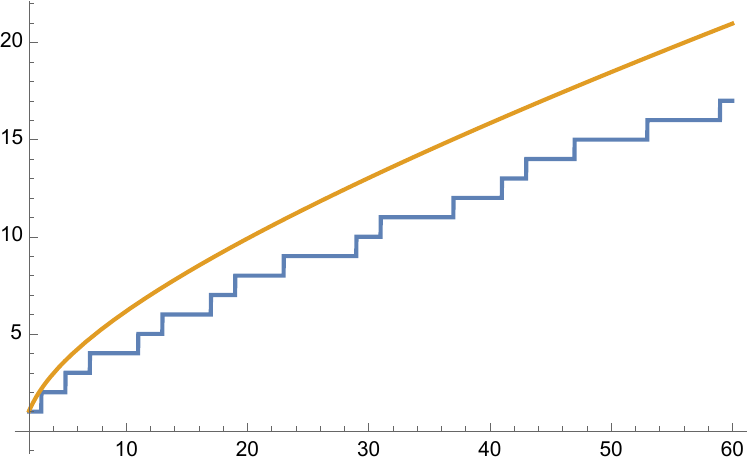}
\end{center}
\caption{The values of $\pi (x)$ and $\operatorname{Li}(x)$ for $x\leq 60$.  }
\end{figure}

 Numerical evidence seems to suggest that
$
\pi(x)<\operatorname{Li} x,
$
but J. Littlewood showed in 1914 that this is incorrect and that $
\pi(x)-\operatorname{Li}( x)
$
changes sign infinitely often\endnote{Littlewood's famous 1914 result (Sur la distribution des nombres premiers, 
C. R. Acad. Sci. Paris 158 (1914), 1869-1872) that $\pi(x) - \mathrm{Li}(x)$ changes sign infinitely often demonstrated that the error term in the prime number theorem exhibits complex oscillatory behavior, challenging the empirical observation that $\pi(x) < \mathrm{Li}(x)$ for all computed values. The first effective bound for such a sign change was given by Skewes (On the difference $\pi(x) - \operatorname{li}(x)$, 
J. London Math. Soc. 8 (1933), 277-283), who showed (assuming RH) that a crossing occurs before $$B=\exp\left(\exp\left(\exp(79)\right)\right), \ \ \exp(79)\approx 2.03828\times 10^{34}.$$ This enormous bound has been dramatically improved  by Lehman (On the difference $\pi(x)-\operatorname{li}(x)$, 
Acta Arith. 11 (1966), 397-410), who introduced the key idea of deriving an explicit formula for $u e^{-u / 2}\left(\pi\left(e^u\right)-\operatorname{Li}\left(e^u\right)\right)$ averaged by a Gaussian kernel. It was further improved  by  te Riele (to approximately $6.69 \times 10^{370}$), Bays and Hudson  (to approximately $1.4 \times 10^{316}$), and most recently by Chao and Plymen, Saouter,  Demichel and Trudgian.}.

\medskip

 Riemann's article in its original published form  is only  9 pages long, but in its depth and impact, and the number of new ideas it introduced,  is hardly surpassed.  The celebrated {\it Riemann hypothesis}, the best-known problem in mathematics,  and one of the seven millennium problems chosen by the Clay Mathematics  Institute,   is stated in this paper.
As Riemann  mentions in his  introduction,   he  wrote the  paper on the occasion of being elected as a corresponding member of the Berlin Academy in 1859. Riemann's ambitious goal in this paper was  to give an exact formula for the number of primes less than a given number. He gave a formula, now known as {\it Riemann's explicit formula},  which expresses the prime counting function in terms of non-trivial zeros of the zeta function and  places the set of prime numbers in a remarkable duality with the set
of non-trivial zeros of the zeta function.

\vskip 0.5cm

\begin{figure}[H]
\begin{center}
\includegraphics[scale=0.5]{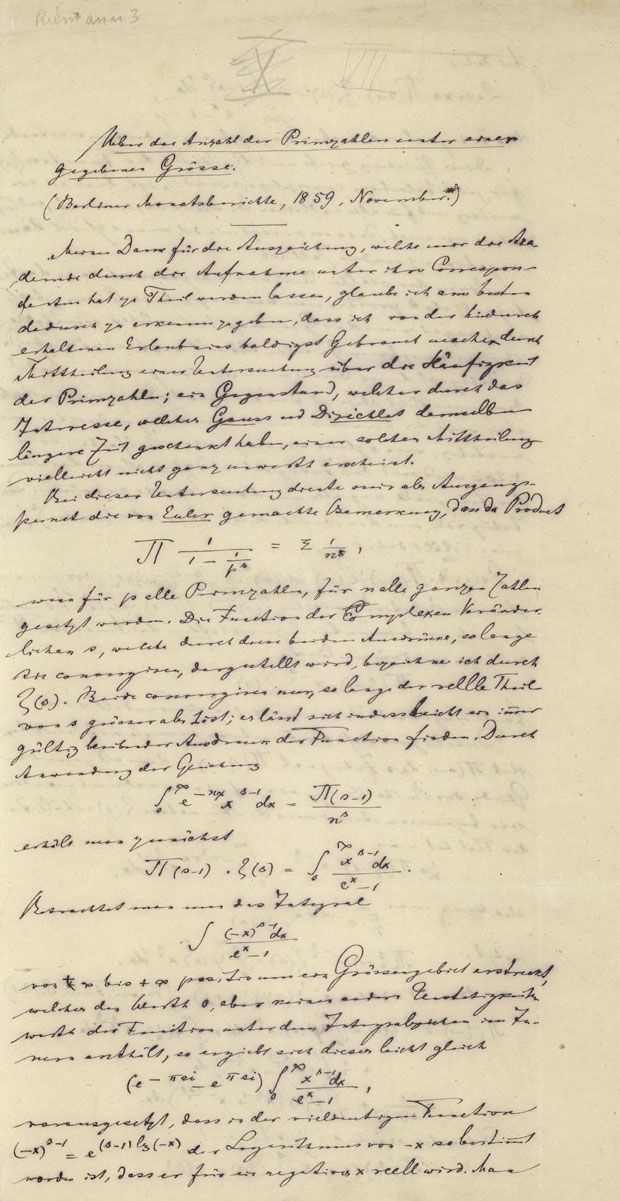}
\end{center}
\caption{Page one of a fair copy of Riemann's 1859 paper, probably in Alfred Clebsch's hand.   G\"{o}ttingen Library.  }
\end{figure}

Let us summarize the innovations and radically new ideas brought in by Riemann in his paper.

\begin{itemize}

\item The extension of the domain of the zeta function to the complex plane. From the outset he considers
$$ \zeta (s)= \sum_{n=1}^{\infty} \frac{1}{n^s}, \quad \quad \Re (s)>1$$
as a manifestly holomorphic function in the complex domain $\Re (s)>1$ and  the same goes for the Euler product formula which he writes in the form
$$ \prod \frac{1}{1- \frac{1}{p^s}} =\sum \frac{1}{n^s}.$$
This of course opened up the possibility of using results of Cauchy's newly developed complex analysis as well as Riemann's own results in complex analysis which he had developed in his doctoral thesis.  This had a big advantage over Euler's initial treatment of the zeta function as a function of a real variable.  Even Dirichlet in his celebrated work on primes in arithmetic progression in 1837  considered the  Dirichlet $L$-function as a function on the real line only.

 \item Analytic continuation and functional equation for the zeta function.  Riemann was a master of both complex analysis and Fourier analysis. His doctoral thesis was on the theory of holomorphic functions in one complex variable and his Habilitation thesis was on convergence of trigonometric  series. Together with Cauchy and Weierstrass, he is one of the founders of the theory of holomorphic functions, and the Cauchy-Riemann equations are named after Cauchy and him.
He put his mastery of both subjects to good use in creating the modern theory of the zeta function. Riemann gave two different proofs of analytic continuation and of the functional equation based on complex analysis and Fourier analysis respectively.  This showed that $\zeta (s)$ can be extended to a meromorphic function on the whole complex plane with just one (simple) pole at $s=1$. Then the  functional equation in a slightly modified form reads as
$$ Z(s) =Z(1-s),$$
where the so-called {\it completed zeta function}  $Z(s)$ is defined as
$$ Z(s) = \pi^{-\frac{s}{2}} \Gamma\left(\frac{s}{2}\right) \zeta (s).$$

  Riemann's first proof of the analytic continuation and functional equation is based on complex analysis and skillful use of the residue theorem along the imaginary axis by changing the integration contour.  This proof did not find many applications to  similar problems of analytic continuation and functional equation for Dirichlet or Hecke $L$-functions or  Dedekind zeta functions in number theory and we won't recall it here.   Riemann's second proof relies on techniques of Fourier analysis and derives both the analytic continuation and the functional equation from the so-called Jacobi inversion formula for the theta function. This second proof has a universal character and is a blueprint for proofs of similar statements in number theory and is also widely used in spectral geometry.

Let us recall that Jacobi's theta series is defined for real $t >0$  as
$$\theta (t) = \sum_{n=-\infty}^{\infty} e^{-\pi n^2 t}.$$
Using the Poisson summation formula applied to the function $e^{-\pi t x^2}$, one obtains  Jacobi's remarkable  inversion formula for the theta series as  
$$ \theta (t) =\frac{1}{\sqrt{t}} \theta\left(\frac{1}{t}\right).$$
Riemann used the Mellin transform to relate the zeta function  to the theta functions using the identity 
\begin{eqnarray}\label{Gamma1}
n^{-s} = \frac{1}{\Gamma (s)} \int_0^{\infty} x^{s} e^{-nx} \frac{dx}{x}, \quad \quad n>0,
\end{eqnarray}
where $\Gamma (s)$ is  Euler's Gamma function defined for $\text{Re} (s)>0$ as 
$$ \Gamma (s) = \int_0^{\infty} x^{s} e^{-x} \frac{dx}{x}.  $$
% $$ n! = \int_0^{\infty} x^{n+1} e^{-x} \frac{dx}{x}.    $$
And that is all that Riemann needed  for his second proof of the analytic continuation and functional equation as we quickly sketch now. 
Summing the relations \eqref{Gamma1}, with $s/2$ in place of $s$ and $\pi n^2$ in place of $n$, for $n=1, 2, \ldots$, one obtains
$$ \pi^{-\frac{s}{2}} \Gamma\left(\frac{s}{2}\right)   \zeta (s) =\int_0^{\infty} \psi (t) t^{\frac{s}{2}}  \frac{dt}{t}, $$
where
$$ \psi (t)= \sum_{n=1}^{\infty} e^{-n^2\pi t} = \frac{1}{2} (\theta (t) -1).$$
Now by dividing the integral as $\int_0^{\infty} = \int_0^{1} + \int_1^{\infty}$, and using the functional equation for $\theta (t)$, one can easily deduce both the analytic continuation and functional equation of $\zeta (s)$.
What is remarkable about this second proof of Riemann is its utility in a variety of other cases where one wants to prove similar statements about related functions, like Dirichlet $L$-functions and Dedekind zeta functions of number fields. With tools afforded by harmonic analysis over locally compact abelian groups, this became a primary tool in Tate's thesis.

\item Riemann's explicit formula.  
 Let $\pi'(x)$ be the number of primes less than $x$ with $\frac{1}{2}$ added when $x$ is prime. Riemann  found, for the counting function 
$$
f(x):=\sum \frac{1}{n} \pi'\left(x^{\frac{1}{n}}\right),
$$
the following formula involving the integral logarithm function $\operatorname{Li}(x)=\int_0^x \frac{d t}{\log t}$ (principal value at $t=1$),
\begin{equation}\label{piriemann}
f(x)=\operatorname{Li}(x)-\sum_\rho \operatorname{Li}\left(x^\rho\right)+\int_x^{\infty} \frac{1}{t^2-1} \frac{d t}{t \log t}-\log 2
 \end{equation}
in terms  of the non-trivial zeros $\rho$ of the analytic continuation  of the  zeta function
$
\zeta(s)=\sum \frac{1}{n^s}.
$
Riemann's explicit formula \eqref{piriemann} shows that the magnitude of the oscillations of primes around their expected position is controlled by the real parts of the zeros of the zeta function. The error term in the prime number theorem is closely related to the position of the zeros: let $\beta$ be the upper bound of the real parts of the zeros; then 
\begin{equation}\label{piriemannerror} \pi(x)-\operatorname{Li}(x)=O\left(x^\beta \log x\right). 
\end{equation} 
\end{itemize}

\vskip 0.7cm

\begin{tcolorbox}[colback=white, colframe=black]
\begin{center}
\centering
\includegraphics[scale=0.6]{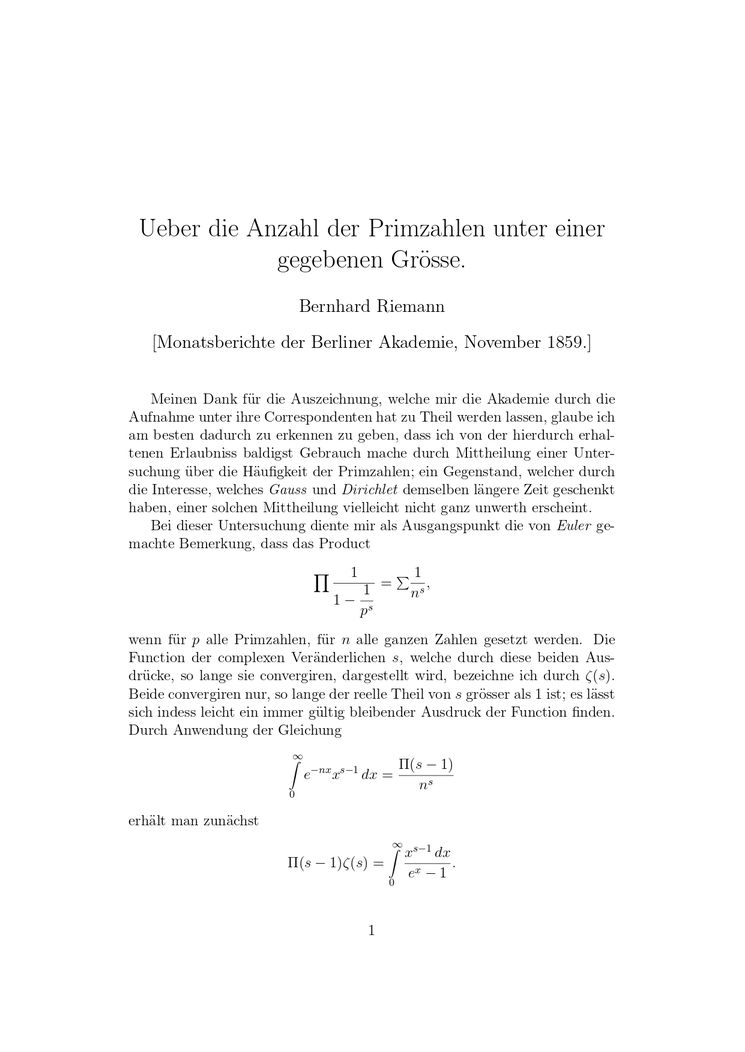}\\
\smallskip 
\smallskip
The first page of Riemann's 1859 paper, in a modern transcription 
\end{center}
\end{tcolorbox}

\vskip 0.5 cm

Note that \eqref{piriemann} as written does not make sense for the following reason: the value of the term $x^\rho$ in the argument of the integral logarithm is unchanged  if one replaces $\rho$ by $\rho+\frac{2\pi i n}{\log x}$ for $n\in \Z$, and in fact the complex numbers $x^\rho$ for fixed $x$ accumulate infinitely (at least since there are infinitely many zeros on the critical line) on the circle of radius $\sqrt x.$  This  precludes any type of convergence for the infinite sum whose general term should tend to zero if it is conditionally convergent. 

\medskip 

We shall now explain how Riemann was making sense of this expression by defining carefully which branch of the integral logarithm needs to be used in order to give a meaning to the individual terms in the sum. This is done toward the end of his paper and it is a good idea to try to decipher that part without looking for help in books (for instance in the classical book of  Edwards   on the zeta function). If one looks carefully at what Riemann wrote, what one finds is a very tricky calculation, in which there are several key steps.  He starts from
$$
f(y)=\frac{1}{2 \pi i} \int_{a-\infty i}^{a+\infty i} \frac{\log \zeta(s)}{s} y^s d s,
$$
with $a>1$, which he reformulates using integration by parts as
$$
f(x)=-\frac{1}{2 \pi i} \frac{1}{\log x} \int_{a-\infty i}^{a+\infty i} \frac{d \frac{\log \zeta(s)}{s}}{d s} x^s d s.
$$
The next  step is to consider the terms which come from the factorization of the $\xi$ function, $\xi(s):=\frac{1}{2}s(s-1)\pi^{-s/2}\Gamma(s/2)\zeta(s)$,   by means of its zeros. Riemann denotes by the letter $\alpha$ the zeros of $t\mapsto\xi(\frac12+it)$, and he  uses the letter $\beta$ for the zeros of $\zeta$.
And he soon reaches a key expression which he then needs to compute. It is of the form 
$$
\pm \frac{1}{2 \pi i} \frac{1}{\log x} \int_{a-\infty i}^{a+\infty i} \frac{d\left[\frac{1}{s} \log \left(1-\frac{s}{\beta}\right)\right]}{d s} x^s d s.
$$
And he uses the following technique. He takes the derivative with respect to the parameter $\beta$, which at the end of the day is a fixed number, which will be one of the non-trivial zeros of zeta. 
$$
\frac{d\left[\frac{1}{s} \log \left(1-\frac{s}{\beta}\right)\right]}{d \beta}=\frac{1}{(\beta-s) \beta}.
$$
So when he differentiates the expression which has a logarithm in it, he finds a very  simple expression, which is $1/((\beta - s)\beta)$. And then when he plugs this expression into the integral he has to compute, he finds\footnote{Using  integration by parts to trade the denominator $\log x$ for the $d/ds$.}, using the residue theorem
 as soon as $a>\Re(\beta)$,
$$-\frac{1}{2 \pi i} \int_{a-\infty i}^{a+\infty i} \frac{x^s d s}{(\beta-s) \beta}=\frac{x^\beta}{\beta}.$$
 Now it is difficult to compute the primitive of $x^\beta/\beta$ as a function of $\beta$. So instead he writes it, provided that the real part of $\beta$ is positive,  as an integral 
$$
\frac{x^\beta}{\beta}=\int_{0}^x y^{\beta-1} d y.
$$
 And then of course one can take the primitive in $\beta$ simply by dividing the integrand by $\log y$. This means that at the end of the day, the integral he has to compute is, provided that the real part of $\beta$ is positive,
$$
\begin{aligned} & \frac{1}{2\pi i} \frac{1}{\log x} \int_{a-\infty i}^{a+\infty i} \frac{d\left[\frac{1}{s} \log \left(1-\frac{s}{\beta}\right)\right]}{d s} x^s d s \\ & =-\frac{1}{2 \pi i} \int_{a-\infty i}^{a+\infty i} \frac{1}{s} \log \left(1-\frac{s}{\beta}\right) x^s d s=\int_{0}^x \frac{y^{\beta-1}}{\log y} d y+\text { const. }\end{aligned}
$$
 And it is here that one will see the relation with the integral logarithm. Indeed one has, at the formal level, and avoiding the pole at $y=1$, with $y^\beta=u$, so that $du=\beta y^{\beta-1}dy$ and $\log u=\beta \log y$,
 $$
 \int_{0}^x \frac{y^{\beta-1}}{\log y} d y=\int_{0}^{x^\beta} \frac{du}{\log u}.  $$
While the variable $y$ follows a straight path from $0$ to $x$ avoiding the pole at $y=1$, the path followed by $y^\beta=u$ is more involved and for instance  for $x=e$ and $\beta=\frac 12 +i \pi$ it looks like

  \begin{center}
\includegraphics[scale=0.7]{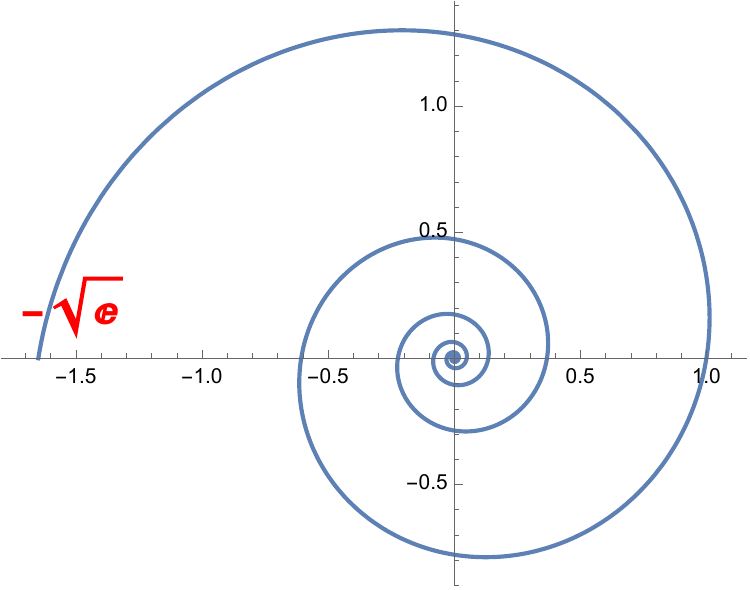}\\
\medskip
\end{center}
In fact to see what happens it is best to  change variables using $y=\exp t.$ The first integral  becomes
$$
\int_{0}^x \frac{y^{\beta-1}}{\log y} d y=\int_{-\infty}^{\log x}\frac{\exp(\beta t)}{t}dt,
$$
and the path followed by $\beta t$ in the complex domain is a straight line $L$ ending at $\beta \log x$ and passing through $0$, which is a pole  that one needs to avoid by slightly deforming the contour. The second integral can be written as
 $$
 \int_{0}^{x^\beta} \frac{du}{\log u}:=\int_{-\infty}^{\beta\log x}\frac{\exp(u)}{u}du.
 $$ 
 This time the natural path is the horizontal line $H$ from $-\infty$ to $\beta \log x$. 

\medskip

   \begin{center}
\includegraphics[scale=0.7]{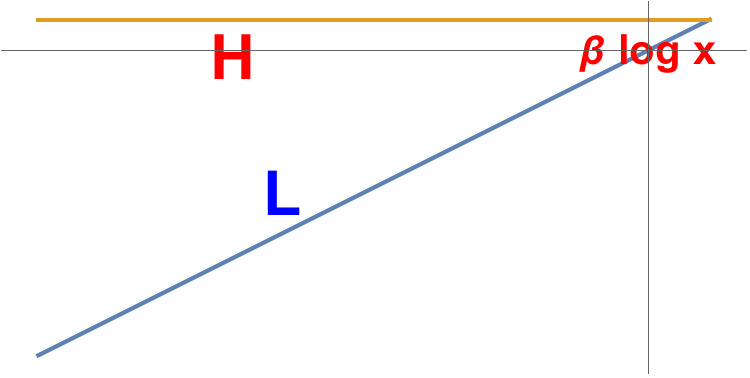}\\
\medskip
\end{center}

\medskip

  As long as one avoids the pole at $0$ on the contour $L$ by going slightly above when $\Im(\beta)>0$ (below when $\Im(\beta)<0$),   one finds that the two integrals give the same result since one controls the  size of the integrand.

This implies that Riemann's formula should be rewritten using instead the exponential integral 
  $$
  \operatorname{Ei}(z)=\int_{-\infty}^z \frac{e^t}{t} d t,
  $$
understood as the principal value for real $z>0$, continued analytically to the plane cut along $(-\infty,0]$, as is \texttt{ExpIntegralEi} in the listing below. The correct form of \eqref{piriemann} is  
\begin{equation}\label{piriemann1}
f(x)=\operatorname{Li}(x)-\sum_{\Im(\rho)>0}\left(\operatorname{Ei}(\rho \log x)+\operatorname{Ei}(\overline \rho \log x)\right)+\int_x^{\infty} \frac{1}{t^2-1} \frac{d t}{t \log t}-\log 2,
 \end{equation}
where  the sum is over the zeros of zeta with positive imaginary part. 

\medskip 

In fact,  in  his  paper,   von Mangoldt\footnote{Journal für die reine und angewandte Mathematik (1895) Volume: 114, pages 255-305.} correctly defines the meaning that he gives, not to the function $\operatorname{Li}(z)$ but to the function $\operatorname{Li}\left(e^w\right)$. Here is what he writes ($l x$ denotes $\log x$):
\begin{quote}
Thirdly, the difference
\[
2 \sum_{\nu=1}^{\infty} \cos \left(\alpha_\nu l x\right) \cdot \int_{-\frac{1}{2}}^{\infty} \frac{\varrho\, x^{-\varrho}}{\varrho^2 + \alpha_\nu^2} \, d\varrho 
- 
2 \sum_{\nu=1}^{\infty} \alpha_\nu \sin \left(\alpha_\nu l x\right) \cdot \int_{-\frac{1}{2}}^{\infty} \frac{x^{-\varrho}}{\varrho^2 + \alpha_\nu^2} \, d\varrho
\]
is equivalent to the sum
\[
- \sum_{\nu=1}^{\infty} \left\{ \operatorname{Li}\left(x^{\frac{1}{2} + i \alpha_\nu}\right) + \operatorname{Li}\left(x^{\frac{1}{2} - i \alpha_\nu}\right) \right\},
\]
as soon as the meaning of the symbol $\operatorname{Li}(e^w)$ is suitably defined for imaginary values of the variable $w$, and it is further specified that the terms in this latter sum are to be ordered according to increasing values of the index $\nu$.

To understand this, consider the complex plane of the variable $w$ as being cut along the real axis from $-\infty$ to $0$, and focus on the region $\boldsymbol{T}$ which simply covers the plane and is bounded by the two edges of this cut. If one restricts the variable $w$ to the interior of this region, it turns out to be possible to define a function $\operatorname{Li}(e^w)$ unambiguously for all values of $w$ such that it coincides, for all positive real values of $w$, with the function $\operatorname{Li}(e^w)$ already defined earlier, and such that it possesses everywhere within the interior of the region $\boldsymbol{T}$ the character of an entire function.
Setting
$
w = u + iv
$,
where  $u$  and  $v$  denote real numbers, and again understanding $h$  as a positive real variable, one only needs to make the following definitions:

\medskip 

	1.	If  $v > 0$, then
$$
\operatorname{Li}\left(e^w\right) = \lim_{h \to \infty} \int_{-h+w}^w \frac{e^z}{z} dz + i\pi;
$$
	2.	If  $v = 0$, then
$$
\operatorname{Li}\left(e^w\right) = \lim_{h \to 0}\left\{\int_{-\infty}^{-h} \frac{e^z}{z} dz + \int_h^w \frac{e^z}{z} dz\right\};
$$
	3.	If  $v < 0$, then
$$
\operatorname{Li}\left(e^w\right) = \lim_{h \to \infty} \int_{-h+w}^w \frac{e^z}{z} dz - i\pi.
$$
It is easily verified that the function  $\operatorname{Li}\left(e^w\right)$ defined in this way indeed possesses the desired properties.
\end{quote}
Thus von Mangoldt was fully aware of the defect of the notation $\operatorname{Li}(x^\rho)$, which unfortunately continued to be  used carelessly. 

\medskip

One can test Riemann's formula with the help of a  computer.  For instance   Mathematica gives, using the sum over the first $m$ zeros of zeta, the expression for $f(x)$, 
\vspace{0.3cm}
\begin{lstlisting}[caption={Mathematica program for \texttt{f(x,m)}}, label={lst:riemann-code}]
f[x_, m_] := (
 LogIntegral[x] 
  -Re[Total[(ExpIntegralEi[ZetaZero[#] Log[x]] + 
        ExpIntegralEi[(1 - ZetaZero[#]) Log[x]]) & /@ Range[m]]]  
  + NIntegrate[1/((t^2 - 1) t Log[t]), {t, x, Infinity}] - Log[2])
\end{lstlisting}
One finds a pretty good agreement by taking the sum over a few thousand  zeros of zeta, and one obtains full confidence in  the validity of \eqref{piriemann1}. 

\medskip

 Riemann's paper will probably remain for a long time as the best mathematical paper ever written, even though he did not produce complete proofs of his assertions and made a small mistake in the constant term\footnote{Using $\log\xi(\frac12)$ (Riemann's $\xi(0)$) instead of $-\log 2=\log\xi(0)$, which is probably a confusion between the two versions of the $\xi$ function: Riemann's $\xi(t)$, now written $\Xi(t)=\xi(\frac12+it)$, and the $\xi(s)$ used here.}. Riemann's formula is the first instance of ``explicit formulas'' relating the primes with the zeros of zeta, which took their definitive general form in the work of André Weil. Given a test function 
$\phi(u)$ of $u\in \R_+^*$ fulfilling suitable regularity conditions\footnote{$\phi$ is continuous and continuously differentiable except for finitely many points at which both $\phi(x)$ and $\phi^{\prime}(x)$ have at most a discontinuity of the first kind, and at which the values of $\phi(x)$ and $\phi^{\prime}(x)$ are defined as the average of the right and left limits there.  $\phi$ also fulfills the decay conditions $\phi(x)=O(x^{\delta})$ as $x\to0$ and $\phi(x)=O(x^{-1-\delta})$ as $x\to\infty$, for some $\delta>0$, which are automatic when $\phi$ has compact support.} and defining its Mellin transform as $\widetilde{\phi}(s)=\int_0^{\infty} \phi(x) x^s \frac{\mathrm{d} x}{x}$, one has the equality, using  the notation $\Lambda(n)$ for the von Mangoldt function\footnote{$\Lambda(n)=\log p$ if $n=p^k$ for some prime $p$ and integer $k \geq 1$, $0$ otherwise.}
\begin{equation}\label{explicitform0} \begin{aligned} \widetilde{\phi}(0)-\sum_\rho \widetilde{\phi}(\rho)+\widetilde{\phi}(1)= & \sum_{n=1}^{\infty} \Lambda(n)\left\{\phi(n)+\frac{1}{n} \phi\left(\frac{1}{n}\right)\right\}+(\log 4 \pi+\gamma) \phi(1) \\ & +\int_1^{\infty}\left\{\phi(u)+\frac{1}{u}\phi\left(\frac{1}{u}\right)-\frac{2}{u} \phi(1)\right\} \frac{\mathrm{d} u}{u-u^{-1}}.\end{aligned}
\end{equation}
Here $\gamma=0.5772\ldots$ is Euler's constant. Fix $q\in (1,2)$. To understand the link between \eqref{explicitform0} and Riemann's formula \eqref{piriemann}, one takes the test function $\phi=\phi_x$ which is equal to $\frac{1}{\log u}$ for $u\in(q,x)$, vanishing  on the interval  $(0,q)$ and on $(x,\infty)$ while fulfilling the regularity condition; in particular, its value at $u=x$ is $\frac{1}{2\log x}$. One has 
$$
\sum_{n=1}^{\infty} \Lambda(n)\left\{\phi_x(n)+\frac{1}{n} \phi_x\left(\frac{1}{n}\right)\right\}=\sum_{n=1}^{\infty} \Lambda(n)\phi_x(n)=\sum \frac{1}{k} \pi'\left(x^{\frac{1}{k}}\right).
$$
Indeed $\Lambda(n)=0$ unless $n=p^k$ is a prime power and $\phi_x(n)=0$ unless $p^k\leq x$, \ie $p\leq x^{1/k}$, in which case $\Lambda(n)\phi_x(n)=\frac 1k$ except if $x=n$, which happens when $x=p^k$ is a prime power. If $x$ is not a prime power one has $ \pi'\left(x^{\frac{1}{k}}\right)= \pi\left(x^{\frac{1}{k}}\right)$ for all $k$ and the above equality follows. When $x=p^k$ is a prime power, both sides are diminished by $\frac{1}{2k}$, so the equality still holds.

\medskip 

Moreover $\widetilde{\phi}_x(1)$ is equal to $\operatorname{Li}(x)-\operatorname{Li}(q)$, and for some constant $c_q$ 
$$
 \widetilde{\phi}_x(0)-\int_1^{\infty}\phi_x(u) \frac{\mathrm{d} u}{u-u^{-1}}=\int_q^{x} \frac{\mathrm{d} u}{u\,\log u}-\int_q^{x}\frac{\mathrm{d} u}{(u-u^{-1})\log  u}=\int_x^{\infty} \frac{1}{t^2-1} \frac{d t}{t \log t} + c_q.
$$
Finally, following the above discussion of the exponential integral, one obtains the equality 
$$
\widetilde{\phi}_x(\rho)=\operatorname{Ei}(\rho \log x)-\operatorname{Ei}(\rho \log q),
$$
so that the explicit formula \eqref{explicitform0} proves Riemann's formula up to an overall additive constant.\newline
  Von Mangoldt in his paper\footnote{von Mangoldt, H., Zu Riemanns Abhandlung `Ueber die Anzahl der Primzahlen unter einer gegebenen Grösse'. J. Reine Angew. Math. 114, 255-305 (1895).} deduced Riemann's formula from the simpler equality 
    \[
    \psi(x) = x - \sum_{\rho} \frac{x^{\rho}}{\rho} - \log(2\pi) - \frac{1}{2}\log(1-x^{-2}),
    \]
    where $\psi(x) = \sum_{p^k \leq x} \log p$ is the Chebyshev function mentioned above, except that the term with $p^k=x$ is counted with weight $\frac12$ when $x$ is a prime power, as for $\pi'$ in Riemann's formula. We leave it to the reader to obtain it as a special case of \eqref{explicitform0}. Note that as in Riemann's case the $\sum_{\rho}$ is taken as the limit of the partial sums for $-T\leq \Im(\rho)\leq T$ and fails to be absolutely convergent. The error term is of the order of $(\log T)^2/T$.

\section{Three episodes in the  history of  the Riemann hypothesis}

Before turning to the main topic of this chapter—the noncommutative geometric approach to the Riemann hypothesis—we pause to give a brief survey of some of the major attempts to prove the Riemann hypothesis or its analogues over the past century and a half. The history of these efforts is extraordinarily rich, spanning number theory, algebraic geometry, spectral theory, and even mathematical physics. Entire books have been devoted to this quest, and it would be impossible in just a few pages to do full justice to the scope and depth of the subject. Nevertheless, we shall try to highlight a few particularly influential episodes that not only shaped our understanding of the Riemann hypothesis but also opened new avenues of research across mathematics.

\medskip 

Attempts to prove RH have taken many different shapes. Here, we describe three broad episodes in this long quest: the proof of RH analogues over finite fields, the insight from the Selberg trace formula, and the probabilistic ideas from random matrix theory that emerged in the late 20th century.

\subsection*{RH over finite fields: from elliptic curves to the Weil conjectures}

The first major success came not for \(\zeta(s)\) itself but for \emph{analogues over finite fields}.
For an elliptic curve \(E\) over a finite field \(\F_q\), one defines the zeta function
\[
Z(E,t) = \exp\left(\sum_{n=1}^\infty \#E(\F_{q^n})\,\frac{t^n}{n}\right).
\]
Following Emil Artin's thesis (1921), Helmut Hasse showed in the 1930s that
\[
Z(E,t)=\frac{1-at+qt^2}{(1-t)(1-qt)},
\]
where \(a=q+1-\#E(\F_q)\), and the \emph{Hasse bound} \(|a|\le 2\sqrt{q}\) implies the ``Riemann hypothesis'' for \(Z(E,t)\): its two non-trivial zeros have absolute value \(q^{-1/2}\).

\medskip 

Andr\'e Weil, inspired by this, proved in the 1940s that for any smooth projective curve \(C/\F_q\),
\[
Z(C,t)=\frac{P(t)}{(1-t)(1-qt)},
\]
with \(P(t)\) a polynomial of degree \(2g\) (\(g\) = genus of \(C\)), and all roots satisfy \(|\alpha_i|=q^{-1/2}\). This was a full analogue of RH for curves over finite fields.
Weil's strategy blended \emph{algebraic geometry}, \emph{number theory}, and a deep use of correspondences on curves. Later, the \emph{Weil conjectures} extended this to higher-dimensional smooth projective varieties over finite fields: 
\begin{itemize}
    \item Rationality of the zeta function,
    \item Functional equation,
    \item Analogue of RH: the eigenvalues of Frobenius on the \(i\)-th cohomology group have absolute value \(q^{i/2}\).
\end{itemize}

This grand vision was completed by Grothendieck's \(\ell\)-adic cohomology and Deligne's proof of the \emph{Weil conjectures} in the 1970s, culminating in the analogue of RH for all smooth projective varieties over finite fields.

\subsection*{The Selberg trace formula: spectral insights}

In the 1950s, Atle Selberg discovered his celebrated \emph{trace formula} for Riemann surfaces \(X=\Gamma\backslash \mathbb{H}\), where \(\Gamma\) is a discrete cocompact torsion-free subgroup of \(\mathrm{PSL}(2,\mathbb{R})\). The formula links two worlds:
\begin{itemize}
    \item The spectrum of the Laplacian \(\Delta\) on \(X\), with eigenvalues \(\lambda_n=\frac 14+r_n^2\),
    \item The length spectrum of closed geodesics on \(X\).
\end{itemize}

Schematically,
\[
\sum_j h(r_j) = \text{(continuous term)} + \sum_{\{\gamma\}} \frac{\ell(\gamma_0)}{2\sinh(\ell(\gamma)/2)}\,g(\ell(\gamma)),
\]
where \(h\) and \(g\) are Fourier transforms of each other, and \(\ell(\gamma)\) are the lengths of closed geodesics, with \(\ell(\gamma_0)\) the length of the primitive one.

This looks tantalizingly similar to the \emph{explicit formulas} in analytic number theory, where sums over the zeros of \(\zeta(s)\) relate to sums over primes. Indeed, for the \emph{Selberg zeta function}
\[
Z_X(s)=\prod_{\{\gamma_0\}}\prod_{k=0}^\infty (1-e^{-(s+k)\ell(\gamma_0)}),
\]
Selberg proved an analogue of RH: all non-trivial zeros satisfy \(\Re(s)=\tfrac12\), apart from finitely many real zeros in the interval \((0,1]\) which come from the eigenvalues smaller than \(\tfrac14\).
The trace formula thus gives a direct spectral interpretation of RH in this geometric setting, suggesting, at least philosophically, that the classical RH for \(\zeta(s)\) might one day be attacked via a yet-unknown trace formula or spectral theory on some arithmetic space.

\subsection*{Random matrices: statistics of zeros}

A third major episode began with Hugh Montgomery in the 1970s, who studied the pair correlation of zeros of \(\zeta(s)\) on the critical line. He conjectured that the scaled zeros \(\tfrac{\gamma}{2\pi}\log(\tfrac{\gamma}{2\pi})\), where \(\tfrac12+i\gamma\) runs over these zeros with \(\gamma>0\), behave statistically like the eigenvalues of large random Hermitian matrices from the \emph{Gaussian Unitary Ensemble (GUE)} in random matrix theory, with pair correlation function
\[
R_2(x)=1 - \left(\frac{\sin \pi x}{\pi x}\right)^2.
\]
Freeman Dyson immediately recognized this formula from random matrix theory.
Andrew Odlyzko's massive computations in the 1980s and 1990s confirmed striking agreement between the zeros of \(\zeta(s)\) and GUE eigenvalues.
Finally, in 2000, Keating and Snaith proposed a random matrix model for the moments of \(\zeta(s)\):
\[
\int_0^T |\zeta(\tfrac12+it)|^{2k}\,dt \quad \leftrightarrow \quad \mathbb{E}\bigl(|\det(I-U)|^{2k}\bigr),
\]
where \(U\) is a random unitary matrix. This conjecture gives precise predictions for the asymptotics of moments, far beyond what classical methods yield, and ties the zeta function even closer to quantum chaos and spectral statistics.

\medskip 

One of the most surprising properties of the Riemann zeta function $\zeta(s)$ arises not from its zeros but from its \emph{universality} in the sense of Voronin (1975). Roughly speaking, Voronin's theorem asserts that the shifts of $\zeta(s)$ along vertical lines in the critical strip approximate \emph{any} nonvanishing analytic function arbitrarily well. More precisely, let 
\[
K \subset \{\, s \in \mathbb{C} : \tfrac{1}{2} < \Re(s) < 1 \,\}
\]
be a compact set with connected complement, and let $f$ be any function analytic and nonvanishing on $K$. Then for every $\epsilon > 0$, there exists a real $T > 0$ such that  
\[
\max_{s \in K} \bigl|\, \zeta(s + iT) - f(s) \,\bigr| < \epsilon.
\]
In other words, the family of vertical shifts $\{ \zeta(s+iT) : T \in \mathbb{R} \}$ is dense in the space of nonvanishing analytic functions on $K$ with respect to the uniform norm.

\medskip 

This result is striking because it shows that the seemingly rigid and arithmetic object $\zeta(s)$ encodes \emph{universal analytic behavior:} by sliding up the critical strip, we can approximate arbitrary nonvanishing analytic shapes. It connects analytic number theory with approximation theory and even dynamical systems, suggesting that the zeta function has a kind of ``chaotic richness'' in its values, reminiscent of universal properties in other areas of mathematics and physics.

\medskip 

\begin{center}
\begin{tikzpicture}[>=latex, x=6cm, y=0.25cm]
  % Axes
  \draw[->] (0.4,0) -- (1.12,0) node[below] {$\Re(s)$};
  \draw[->] (0.4,0) -- (0.4,20.5) node[left] {$\Im(s)$};

  % Critical strip boundaries: Re(s)=1/2 and Re(s)=1
  \draw[dashed] (0.5,0) -- (0.5,20) node[above right] {$\Re(s)=\tfrac12$};
  \draw[dashed] (1.0,0) -- (1.0,20) node[above] {$\Re(s)=1$};

  % Compact set K (rectangle)
  \fill[blue!25, draw=blue!50] (0.60,3.0) rectangle (0.90,5.0);
  \node[blue!60] at (0.75,5.4) {$K$};

  % Sample vertical shifts s+iT along Re(s)=0.75
  \foreach \t in {7,10,14,17} {
    \draw[red, line width=0.8pt] (0.75,\t) ++(-0.01,0.18) -- ++(0.02,-0.36);
    \draw[red, line width=0.8pt] (0.75,\t) ++(-0.01,-0.18) -- ++(0.02,0.36);
  }
  \node[red] at (0.78,18.6) {$s+iT$};

\end{tikzpicture}
\end{center}

\medskip 

From the complete proof of RH analogues over finite fields, through Selberg's trace formula for Riemann surfaces, to the probabilistic insights from random matrices, each episode has deepened our understanding of the Riemann hypothesis.
Yet, despite these triumphs, the original RH for \(\zeta(s)\) over \(\mathbb{Q}\) long remained unresolved\footnote{See, however, the announcement mentioned at the beginning of this chapter: on 21 November 2026, the Lean FRO and the Mathlib Initiative jointly certified that both the statement and the proof of the Riemann hypothesis, written in Lean, are correct, while the new ideas of this proof remain to be understood.}. These three stories show how ideas from algebraic geometry, spectral theory, and mathematical physics converge toward the same elusive goal, continuing to inspire new generations of mathematicians.

\section{A formula for the number of primes $\pi(n)$}
In his lecture given in Seattle in August 1996, on the occasion of the 100th  anniversary of the proof of the prime number theorem, Atle Selberg comments on  Riemann's paper: 
\begin{quote}{\it ``It is clearly a preliminary note, and might not have been written if L. Kronecker had not urged him to write up something about this work (letter to Weierstrass, Oct. 26, 1859). It is clear there are holes that need to be filled in, but also clear that he had a lot more material than is in the note. What also seems clear: Riemann is not interested in an asymptotic formula, not in the prime number theorem, what he is after is an exact formula!"}
\end{quote}
But it would be misleading to believe that an exact formula for the function $\pi(n)$ giving the number of primes less than or equal to $n$ is necessarily complicated.  The key to a simple formula is given by Wilson's theorem, discussed as follows by C. F. Gauss in the French translation of 1807 of his {\it Disquisitiones}\endnote{Our translation from the French:\begin{quote}
\it
``This elegant theorem, ordinarily stated as follows: The product of all the numbers less than a prime number, increased by one, is divisible by that prime number, was published by Waring, who attributed it to Wilson (\textit{Meditationes Algebraicae}, 3rd Ed., p.~380); but neither of them was able to prove it, and Waring admits that the proof seemed to him all the more difficult since there is no notation by which one can express a prime number. For our part, we believe that the proof of such truths must come from the principles themselves rather than from the notation.  

Lagrange later provided a proof (\textit{Nouv. Mém. de l’Académie de Berlin}, 1771), based on the consideration of the coefficients appearing in the expansion of the product  
\[
(x+1)(x+2)(x+3)\cdots(x+p-1),
\]
and he shows that, when this product is written as  
\[
x^{p-1} + A x^{p-2} + B x^{p-3} + \cdots + M x + N,
\]
all the coefficients \(A,B,\ldots,M\) are divisible by \(p\); moreover,
\[
N = 1 \cdot 2 \cdot 3 \cdots (p-1).
\]
Now if \(x=1\), the product is divisible by \(p\); but then it is congruent to \(1+N \pmod p\), hence \(1+N\) is divisible by \(p\).  

Finally, Euler (\textit{Opusc. analyt.}, Vol.~I, p.~329) gave a proof which is essentially the same as the one we have just described; thus, since such men did not consider this subject unworthy of their attention, we hope we will not be disapproved for offering yet another way to prove this theorem.  

We say that two numbers are associated, following Euler, if their product is congruent to unity. Under this definition, by the previous section, every positive number less than \(p\) always has a unique associated number less than \(p\); and it is easy to prove that among the numbers \(1,2,3,\ldots,p-1\), only \(1\) and \(p-1\) are associated to themselves, for such numbers must satisfy the congruence \(x^2 \equiv 1 \pmod p\), which has only the two roots \(1\) and \(p-1\). Removing these two numbers, the remaining numbers \(2,3,4,\ldots,p-2\) can be paired with their distinct associates; thus, their product is congruent to \(1\); finally, multiplying by \(p-1\), the product of all  
\[
1 \cdot 2 \cdot 3 \cdot 4 \cdots (p-1) \equiv p-1 \equiv -1 \pmod p.\text{''}
\] 
\end{quote}}:

\begin{quote}{\it ``Ce théorème élégant qu'on énonce ordinairement de cette manière: Le produit de tous les nombres plus petits qu'un nombre premier étant augmenté de l'unité, est divisible par ce nombre premier, a été publié par Waring qui l'attribue à Wilson (Meditationes Algeb. Ed. 3, p. 380); mais aucun des deux n'a pu le démontrer, et Waring avoue que la démonstration lui en semble d'autant plus difficile qu'il n'y a point de notation par laquelle on puisse exprimer un nombre premier; pour nous, nous pensons que la démonstration de cette sorte de vérités doit être puisée dans les principes plutôt que dans la notation. Lagrange en a depuis donné une démonstration (Nouv. Mém. de l'Ac. de Berlin,  1771), dans laquelle il s'appuie sur la considération des coefficients que l'on trouve en développant le produit
$$
(x+1)(x+2)(x+3) \ldots(x+p-1):
$$
et il fait voir qu'en supposant ce produit
$$
=x^{p-1}+A x^{p-2}+B x^{p-3}+\text { etc. }+M x+N \text {, }
$$
les coefficients $A, B$, etc. $M$ sont divisibles par $p$; or 
$$
N=1 \cdot 2 \cdot 3 \cdots p-1 .
$$
Maintenant si $x=1$, le produit est divisible par $p$; mais alors il sera $\equiv 1+N \pmod p$, donc $1+N$ est divisible par $p$.
Enfin Euler (Opusc. analyt. T. I, p.~329) en a donné une démonstration qui rentre dans celle que nous venons d'exposer; ainsi puisque de tels hommes n'ont pas cru ce sujet indigne de leurs méditations, nous espérons qu'on ne nous désapprouvera pas d'offrir encore ici une autre manière de démontrer ce théorème.\newline
77. Nous dirons que deux nombres sont associés, comme l'a fait Euler, lorsque leur produit sera congru à l'unité. Cela posé, par la section précédente, tout nombre positif moindre que $p$, aura toujours un nombre associé moindre que $p$ et il n'en aura qu'un; or il est facile de prouver que parmi les nombres $1,2,3, \ldots p-1$, il n'y a que $1$ et $p-1$ qui soient eux-mêmes leurs associés, car ceux qui jouiront de cette propriété seront donnés par la congruence $x^2\equiv 1$ qui ne peut avoir que deux racines $1$ et $p-1$. Supprimant donc ces deux nombres, les autres $2,3,4 \ldots p-2$, seront associés deux à deux; donc leur produit sera $\equiv \mathrm{1}$; enfin multipliant par $p-1$, le produit de tous $1 \cdot 2 \cdot 3 \cdot 4 \ldots p-1 \equiv p-1 \equiv-1$."}
\end{quote}
One can be a bit more precise and assert that for $p>2$ prime, the residue of $(p-1) !$ modulo $2 p$ is $p-1$. Indeed  $(p-1) !-(p-1)$ is divisible by $p$ by Wilson's theorem and is divisible by $2$  by the evenness of $p-1$. Thus for $p>2$ prime,
$$
\sin ^2\left(\frac{\pi \Gamma(p)}{2 p}\right)=\sin ^2\left(\frac{\pi(p-1)}{2 p}\right)=\cos ^2\left(\frac{\pi}{2 p}\right) .
$$
For $k>4$ not prime the quotient $(k-1) ! / k$ is an even integer.  Indeed, either one can factor $k=nm$ with $1<n<m<k$, and then one of the even numbers $2$, $4$, $6$ that are less than $k$ differs from $n$ and $m$, so that $(k-1) !$ contains, besides the factors $n$ and $m$, an even factor; or $k=p^2$ is the square of a prime $p>2$, and then both $p$ and $2p$ are $<k$ and appear in $(k-1) !$, and their product is $2k$. In both cases $(k-1) ! / k$ is an even integer.  Thus in that case one has
$$
\sin ^2\left(\frac{\pi \Gamma(k)}{2 k}\right)=0.
$$
After controlling the small error term  $1-\cos ^2\left(\frac{\pi}{2 p}\right)\sim \frac{\pi^2}{4p^2}$, and noting that the terms $k=1$ and $k=4$ of the sum, equal to $1$ and $\frac12$, lift it above $\pi(n)$, one thus obtains the simple formula\footnote{Connes, Alain, {\em Around Wilson's theorem}. J. Number Theory 194 (2019), 1-7.}:

\medskip 

{\bf Theorem.} {\it Let $\pi(n)$ be the number of primes $p \leq n$.  Let $n>1$ be an integer.  Then $\pi(n)$ is the integer part of $\sum_{k=1}^n \sin ^2\left(\frac{\pi \Gamma(k)}{2 k}\right)$.}

\medskip 

Another way to state the result is that the number of composite odd numbers $\leq n$, where  $n>3$ is an odd number, is $1+ \lceil \frac 12 \Re(\gamma(n))\rceil$ where $\lceil x\rceil$ is the ceiling function\footnote{The smallest integer $k\geq x$.} and  $\gamma(n)$ is the sum
\begin{equation}\label{gamfeyn}
\gamma(n):=\sum_1^n \exp(i\pi \Gamma(k)/k).
 \end{equation}
This expression is a sum of imaginary exponentials and, using the equality $\Gamma(k)=\int_0^\infty e^{-x}x^kdx/x$, bears  a suggestive resemblance to  the oscillatory Feynman integrals, which are ubiquitous in quantum physics. It is a wide-open question to use the ideas of quantum physics in order to understand the behavior of $\gamma(n)$ when $n\to \infty$. Besides the new feature coming from the discreteness of the sum, 
note that, as shown in \textit{loc.~cit.}, the behavior when $n\to \infty$  of the sum  $$s(n, x)=\sum_{k=1}^n \sin ^2\left(\frac{x \Gamma(k)}{k}\right)$$ is extremely sensitive to the Diophantine properties of the ratio $x/\pi$, thus showing the inherent difficulty of this approach. 
\section{Gradus ad Parnassum:  finitely many primes at a time}\label{gradus}
The Riemann hypothesis (RH) is equivalent to the asymptotic control of the difference $\pi(x)- \operatorname{Li}(x)$ as $O(\sqrt x \log x)$. In this way, it might seem inextricably related to the infinite number of primes and inaccessible using a staircase involving only finitely many primes at a time\footnote{Note, however, that a statement involving only finitely many primes at a time exists since RH is equivalent to the inequality  $|\pi(x)-\operatorname{Li}(x)|<\frac{1}{8 \pi} \sqrt{x} \log (x), \, \forall x \geq 2657$, by the result of Schoenfeld, Lowell (1976), ``Sharper bounds for the Chebyshev functions $\theta(x)$ and $\psi(x)$. II," Mathematics of Computation, 30 (134): 337-360.}. 
In the same vein, the difficulty is often  
primarily attributed to the infinite number of terms within the Euler product: 
\begin{equation}\label{eulerproduct1}
 	\zeta(s) = \prod_p (1- p^{-s})^{-1}.
 \end{equation} 
Thus, it is hard to believe that there exists a property 
$P(n)$, involving only
the Euler factors for primes smaller than $n$, whose validity for all $n$ would be equivalent to RH. 
 \newline
However, contrary to this widespread belief, such a property indeed exists and is conceptual. 
The Euler factors $(1- p^{-s})^{-1}$ are intimately related to the  Riemann-Weil explicit formula, to which each of them contributes by the term
\begin{equation}\label{nonarchcomp}
W_p(F)=(\log p) \sum_{m=1}^{\infty} p^{-m / 2}\left(F\left(p^m\right)+F\left(p^{-m}\right)\right),
\end{equation}
where $F$ is a test function, smooth with compact support on the locally compact group $\R_+^*$. The key fact is that the term associated with the prime $p$
vanishes for any test function whose support is contained in the open interval $(1/p,p)$.

\medskip 

{\bf Fact.}
{\it ${\rm Support}(F)\subset (1/p,p)\Rightarrow W_p(F)=0. $}

\medskip

Letting $Z:=\left\{\rho \in \C\setminus i\R  \left\lvert\, \zeta\left(\frac{1}{2}+i \rho\right)=0\right.\right\}$, the Riemann-Weil explicit formula is
\begin{equation}\label{explicitform}
\sum_Z \widehat{F}(\rho)=\widehat{F}(i / 2)+\widehat{F}(-i / 2)-W_\infty(F)-\sum_p W_p(F),
\end{equation}
where the Fourier transform for the duality between $\mathbb{R}_{+}^*$ and $\mathbb{R}$ is defined by
%\begin{equation}\label{fouriermu}
$\widehat{F}(s):=\int F(u) u^{-i s} d^* u$
%\end{equation} 
and the archimedean contribution $W_\infty(F)$ is, using $d^* x:=d x / x$,
\begin{equation}\label{archcomp}
W_\infty(F)=(\log 4 \pi+\gamma) F(1)+\int_1^{\infty}\left(F(x)+F\left(x^{-1}\right)-2 x^{-1 / 2} F(1)\right) \frac{x^{1 / 2}}{x-x^{-1}} d^* x .
\end{equation} 
The Weil positivity, \ie the positivity of the quadratic form\footnote{$f*g$ denotes the convolution product of functions on the group $\R_+^*$, and $f^*(u):=\overline{ f(u^{-1})}$. } $Q(f):=R(f*f^*)$, where \begin{equation}\label{weilpos}
R(F): =\widehat{F}(i / 2)+\widehat{F}(-i / 2)-W_\infty(F)-\sum_p W_p(F),
\end{equation}
 holds if and only if for each $n$ the restriction of 
$Q$ to functions $f$ with support in $(1/\sqrt n,\sqrt n)$ is positive. The  condition $$P(n) \iff Q(f)\geq 0, \ \forall f \in C^\infty(\R_{+}^*)\mid \operatorname{Support} (f) \subset (1/\sqrt n,\sqrt n)$$  
exactly does the job
since the relevant terms of the Riemann-Weil explicit formula only involve the Euler factors
associated to the primes less than $n$. In other words:

\medskip  

{\bf Fact.}
	{\it $P(n)$ only involves the Euler factors for
primes less than $n$, and RH is equivalent to the validity of $P(n)$ for all $n$.}

\section{The semilocal Weil quadratic form}
In order to understand the meaning of property $P(n)$ defined above and using the notations of \eqref{weilpos}, one considers, given 
 $\lambda>1,$ the restriction $Q W_\lambda$ of the quadratic form $Q$ to functions with support in the interval $\left[\lambda^{-1}, \lambda\right]$   and compares it with the quadratic form defining the inner product in the standard Hilbert space of square-integrable functions with support in the same interval. In fact\footnote{See Proposition 2.1 of  Connes, Alain; Consani, Caterina, {\em Spectral triples and $\zeta$-cycles}. Enseign. Math. 69 (2023), no. 1-2, 93-148.} the  formula $$Q W_\lambda(f, f)=R(f*f^*)$$ defines a lower bounded lower semi-continuous quadratic form $Q W_\lambda: L^2\left(\left[\lambda^{-1}, \lambda\right], d^* u\right) \rightarrow(-\infty,+\infty]$ on the Hilbert space $L^2\left(\left[\lambda^{-1}, \lambda\right], d^* u\right)$  of square-integrable functions for the measure $d^* u:=du/u$ on the interval $\left[\lambda^{-1}, \lambda\right]$. It follows then that one has for each $\lambda>1$ a canonical lower bounded unbounded selfadjoint  operator $A_\lambda$ in the Hilbert space  $L^2\left(\left[\lambda^{-1}, \lambda\right], d^* u\right)$ such that 
\begin{equation}\label{defnal}
	Q W_\lambda(f, f)=\langle A_\lambda f\mid f\rangle.
\end{equation}
 Moreover one can show that the operator $A_\lambda$ has compact resolvent or equivalently has purely discrete  spectrum. In fact its $n$-th eigenvalue is of the order of $\log n$. The operator $A_\lambda$ splits as the direct sum of its restrictions $A_\lambda^\pm$ to test functions fulfilling $f(u^{-1})=\pm f(u)$.\newline
 To summarize, one has 
 \begin{equation}\label{rhequiv}
 	\text{RH}\iff A_\lambda \geq 0, \   \forall \lambda.
 \end{equation}
Since the operator $A_\lambda^+$ has discrete lower bounded spectrum, it admits a smallest eigenvalue. The first  ``experimental" result\footnote{See \textit{loc.~cit.}} is that the smallest eigenvalue of $A_\lambda^\pm$ is minuscule, as are the next $\sim\lambda^2$ ones. For instance,  for $\lambda=5$ the smallest eigenvalue of $A_\lambda^+$ is  $<10^{-122}$ and the  plot of the logarithms of the 25 smallest eigenvalues gives (the smallest appears on the right)
\begin{center}
\includegraphics[scale=0.8]{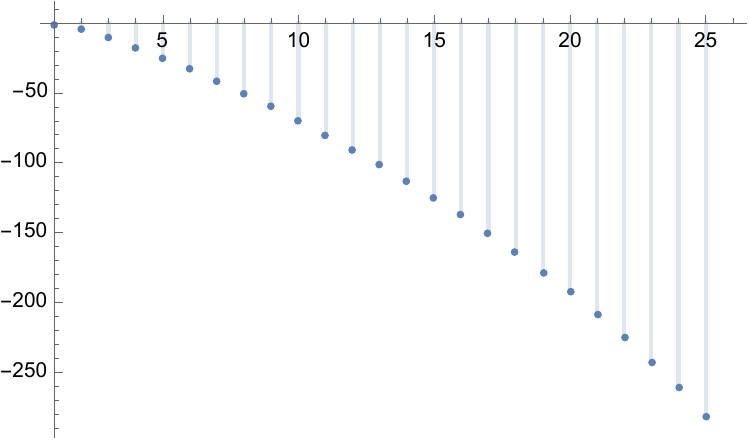}
\end{center}
Assuming RH one knows that the smallest eigenvalue of $A_\lambda^+$ is strictly positive. It cannot be $0$ since the Fourier transform $\phi=\widehat{f}$ of the corresponding eigenfunction $f$ would then vanish at every zero of zeta and this is not possible since the number $n(r)$ of zeros of $\phi$ in the disk of radius $r$ fulfills
$$
n(r)\log 2\leq \log M(2r)-\log\vert\phi(0)\vert \quad (\text{for } \phi(0)\neq 0), \ \ M(r)=\sup \vert \phi(re^{i\theta})\vert 
$$
while by construction one has $\vert \phi(z)\vert\leq c \lambda^{\vert z\vert}$ for some constant $c<\infty$, so that $n(r)=O(r)$.\newline
The deep reason behind the existence of these minuscule eigenvalues is that if one drops the support condition on the test functions $f$ then the Weil quadratic form has a non-trivial radical which contains the range of the map $\cE$ defined on the codimension $2$ subspace $\mathcal{S}_0^{\mathrm{ev}}\subset \mathcal{S}^{\mathrm{ev}}$ of even Schwartz  functions on $\R$ such that $f(0)=\widehat{f}(0)=0$ by
$$
\mathcal{E}(f)(x):=x^{1 / 2} \sum_{n>0} f(n x), \quad \forall f \in \mathcal{S}_0^{\mathrm{ev}}, \quad \forall  x\in \R_+^*.
$$
If the support of the even function $f \in \mathcal{S}_0^{\mathrm{ev}}$ is contained in the interval $[-\lambda, \lambda] \subset \mathbb{R}$, the support of $\mathcal{E}(f)$ is contained in $(0, \lambda] \subset \mathbb{R}_{+}^*$. Moreover the Poisson formula
$$
\mathcal{E}(\widehat{f})(x)=\mathcal{E}(f)\left(x^{-1}\right), \quad \forall f \in \mathcal{S}_0^{\mathrm{ev}}
$$
shows that the support of $\mathcal{E}(f)$ is contained in $\left[\lambda^{-1}, \infty\right)$ provided the support of the even function $\widehat{f}$ is contained in the interval $[-\lambda, \lambda] \subset \mathbb{R}$. Thus if there were a non-zero function $f\in\mathcal{S}_0^{\mathrm{ev}}$ on $\R$ fulfilling 
$$
\text{Support}(f)\subset [-\lambda, \lambda], \ \ \text{Support}(\widehat{f})\subset [-\lambda, \lambda]
$$
$\mathcal{E}(f)$  would be in the radical of the quadratic form $QW_\lambda$. This fails but it ``almost" holds and this explains\footnote{See A. Connes, D. Kastoris, {\it On eigenvalues of the Weil quadratic form}, arXiv:2612.11934, for a precise quantitative result.} the existence of the minuscule eigenvalues of $A_\lambda^\pm$. To be more precise, 
let $P_\lambda$ be the  projection, in the Hilbert space $L^2(\mathbb{R})^{\text {ev}}$ of square-integrable even functions,  given by the multiplication by the characteristic function of the interval $[-\lambda, \lambda] \subset \mathbb{R}$, and $\widehat{P}_\lambda$  its conjugate by the Fourier transform $\mathbb{F}_{e_{\mathbb{R}}}$ associated with the bicharacter \eqref{alphachar}; for functions on $\R$ we write $\widehat{f}=\mathbb{F}_{e_{\mathbb{R}}}f$. The obstruction to obtaining  an element $\mathcal{E}(f)$ of the radical of $Q W_\lambda$ is the equality $P_\lambda \cap \widehat{P}_\lambda=\{0\}$. The seminal work of Slepian and Pollak, discussed below in Section \ref{sectspheroidal}, on band-limited functions then shows that while $P_\lambda \cap \widehat{P}_\lambda=\{0\}$, the angle operator\footnote{The relative position of two closed subspaces of Hilbert space, \ie of a pair of  orthogonal projections $P_j$, was analyzed by J. Dixmier in his paper: {\em Position relative de deux variétés linéaires fermées dans un espace de Hilbert}. (French) Revue Sci. 86 (1948), 387-399.} $\alpha_\lambda$ between these two projections,
 uniquely defined by the condition $0 \leq \alpha_\lambda \leq \pi / 2$
and the equality
\begin{equation}
\sin(\alpha_\lambda) = \, \vert P_\lambda - \, \widehat{P}_\lambda \vert,  \label{sinalpha}
\end{equation}
 admits a finite number $\sim 2 \lambda^2$ of extremely small non-zero eigenvalues whose corresponding eigenfunctions $\psi_{m, \lambda}$ are almost eigenfunctions of the Fourier transform. Each $\psi_{m, \lambda}$ is a function on the interval $[-\lambda, \lambda]$ that one extends by 0 outside that interval. Its Fourier transform $\mathbb{F}_{e_{\mathbb{R}}}\left(\psi_{m, \lambda}\right)$ restricted to the interval $[-\lambda, \lambda]$ is equal to $\chi_m \psi_{m, \lambda}$ where the scalar $\chi_m$ is very close to $(-1)^m$ provided that $m$ is less than $\nu\left(\lambda^2\right) \sim 2 \lambda^2$. 
 One can compare the size of the smallest eigenvalue of the Weil quadratic form $QW_\lambda$ with the size of the rung $\delta_4(\lambda)$ of the Fuchs ladder of Section \ref{tworegimes}, a minuscule number determined by the angle operator $\alpha_\lambda$ (that section explains why the smallest eigenvalue of $A_\lambda^+$ is paired with the rung of index $4$), by plotting the logarithm of these minuscule numbers as a function of $\mu:=\lambda^2$, and one finds a remarkable correlation as shown below where the red plot gives $\log\delta_4(\lambda)$ and the blue plot the log of the smallest eigenvalue of the Weil quadratic form $QW_\lambda$.
 \begin{center}
  \begin{minipage}{0.45\textwidth}
    \includegraphics[scale=0.55]{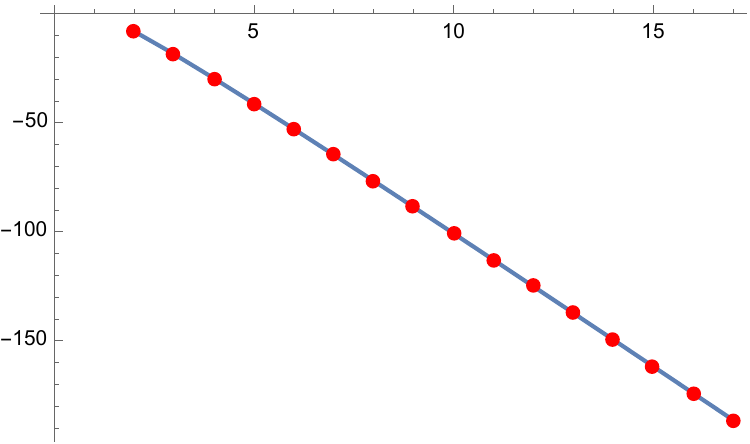}
  \end{minipage}
  \hfill
  \begin{minipage}{0.45\textwidth}
    \includegraphics[scale=0.55]{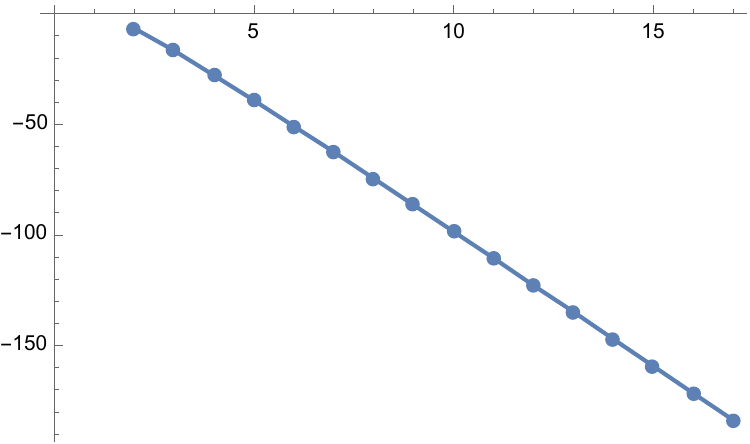}
  \end{minipage}
\end{center}

 After taking care of the two conditions $f(0)=\widehat{f}(0)=0$, the restriction of $\mathcal{E}(f)$ to the interval $\left[\lambda^{-1}, \lambda\right]$ gives rise to a function which we call a ``prolate vector," and on which $Q W_\lambda$ takes non-zero but extremely small values. In fact one can compare, with the help of a  computer\footnote{See   Connes, Alain; Consani, Caterina, {\em Spectral triples and $\zeta$-cycles}. Enseign. Math. 69 (2023), no. 1-2, 93-148.}, the eigenvectors of the Weil quadratic form $Q W_\lambda$ associated to its smallest eigenvalues with the orthogonalization of the prolate vectors obtained using the map $\mathcal{E}$ from the prolate spheroidal wave functions.
 
 With the use of modern computers, one can explore the infrared regime of the spectral realization obtained in the following manner. One considers as a starting point the standard spectral triple corresponding to the circle $S^1$ viewed as a quotient $\R_+^*/\mu^\Z$ of the multiplicative group $\R_+^*$ by powers of $\mu$. The role of the scalar $\mu>1$ is exactly the same as in Riemann's formula where it is played by the number $x$ in his formula for $\pi(x)$,  the number of primes less than $x$. The next step is to consider a rank-one perturbation of the Dirac operator $D_\mu$ initially defined as 
 $$
\left( D_\mu f\right) (u):=-iu\partial_u f(u), \  \  f:\R_+^*/\mu^\Z\to \C.
 $$
 The interval $\left[\lambda^{-1}, \lambda\right]$ is a fundamental domain for the action of $\mu^\Z$ on $\R_+^*$, so that one has a canonical identification 
 $$
 L^2(\R_+^*/\mu^\Z)\simeq L^2(\left[\lambda^{-1}, \lambda\right],d^*u),
 $$
 and the domain of $D_\mu$ is defined by the periodic boundary condition. One then considers, for $N$ a large integer, the restriction $Q W_\lambda^N$ of the Weil quadratic form to the eigenspace of $D_\mu$ corresponding to its eigenvalues of absolute value $\leq  \frac{\pi N}{\log\lambda}$, \ie the span of the eigenvectors $V_n$, $\vert n\vert \leq N$, where
  \begin{equation} \label{vN}
 V_n(u):=(\lambda  u)^{\frac{i \pi  n}{\log (\lambda )}}, \  \ \forall u\in [\lambda^{-1},\lambda].
 \end{equation}
 One then uses the Dirichlet kernel\endnote{In the paper published posthumously in 1868, through Dedekind's editorial efforts, 
\emph{Über die Darstellbarkeit einer Function durch eine trigonometrische Reihe} (On the Representability of a Function by a Trigonometric Series), Abhandlungen der Königlichen Gesellschaft der Wissenschaften zu Göttingen, vol. 13 (1868), pp. 87-132, B.~Riemann analyzed the Dirichlet kernel to extend the theory of Fourier series to more general classes of functions. } $\delta_N = \sum_{n=-N}^{N} V_n$ as an approximation to the evaluation at the boundary.
 \medskip

{\bf Fact.} {\it
 Assume that the lowest eigenvalue of $Q W_\lambda^N$ is simple and that its eigenvector $\xi$ is even\footnote{For the symmetry $\gamma(\xi)(u):=\xi(u^{-1})$.}. Let $D_\mu^N$ be the unique operator  with the same domain as $D_\mu$ in  $L^2( [\lambda^{-1},\lambda],d^*u)$, which agrees with this operator on the kernel of $\delta_N$ and such that $D_\mu^N(\xi)=0$.		Then the spectrum of $D_\mu^N$ is contained in $\R$.
 }

\medskip
The great surprise,  then, is that the spectrum of $D_\mu^N$ gives high-precision approximations to the first non-trivial zeros of the Riemann zeta function using remarkably few terms of the Euler product. For instance,  using only the  primes less than $13$, \ie $\lambda=\sqrt{13}$ and $N=100,$  one obtains\footnote{See A. Connes, {\it The Riemann Hypothesis: past, present and a letter through time}, J. Open Math. Problems 2 (2026), no. 1, 1-52, and A.~Connes, C.~Consani, H.~Moscovici, {\it  Zeta spectral triples}. Applications of noncommutative geometry to gauge theories, field theories, and quantum space-time, 39-76, EMS Ser. Lect. Math., Eur. Math. Soc., Zürich (2026).} for the first 50 zeros an extraordinary accuracy, with errors ranging from $2.6 \times 10^{-55}$ for the first zero to approximately $10^{-3}$ for the fiftieth.  This first result was confirmed by further finer computations\footnote{See R.~Andrews, A.~Connes, A.~La Gatta, arXiv:2611.13129.} and, for instance, for $\lambda=\sqrt{250} <16$ one reproduces the first thousand zeros of $\zeta$, each
with more than 500 correct decimal places, the first one with 1341, and all 2469 zeros up to
height 3000, with a certified count showing that the transform of the ground state $\xi$ of the truncated form $QW_\lambda^N$ has no other zero, real or
complex, in this range. The method we use is general, as is the proof  that all the approximating values lie exactly on the critical line $\Re(s) = 1/2$.
 
\section{The spheroidal wave functions}\label{sectspheroidal} The key discovery of  David Slepian and his collaborators at Bell Labs during the 1960s
is that the  eigenfunctions $\psi_{m, \lambda}$ used above are the prolate spheroidal wave functions,
which are eigenfunctions of the differential operator on $[-\lambda, \lambda]$
\begin{equation}\label{wop}
\mathbf{W}_\lambda:=-\partial_x\left(\left(\lambda^2-x^2\right) \partial_x\right)+(2 \pi \lambda x)^2.\end{equation}
 The prolate wave operator was known long before. In fact it is obtained using  confluence from  the Heun equations.\endnote{Riemann made two foundational contributions to the theory of linear differential equations. In his celebrated 1857 paper \emph{Beiträge zur Theorie der durch die Gauss'sche Reihe $F(\alpha,\beta,\gamma,x)$ darstellbaren Functionen}, he studied the Gauss hypergeometric function as a solution to a second-order linear differential equation with three regular singular points on the Riemann sphere. He introduced what is now known as the \emph{Riemann $P$-symbol} to encode the local exponents and monodromy data of such equations. This marked the beginning of the classification of Fuchsian differential equations by their singularities and monodromy.

In a lesser-known but equally important fragment, dated 20 February 1857 and printed among his posthumous papers (\emph{Werke}, 1876, p.~357), Riemann extended his analysis to linear differential equations of any order with \emph{algebraic coefficients}, allowing for more complicated singularities and branching behavior. This work anticipates the modern viewpoint of studying linear differential equations on algebraic curves and their monodromy representations.

The spheroidal wave equation fits naturally within this Riemannian framework. Although it possesses an \emph{irregular} singularity at infinity—and hence lies outside the strict class of Fuchsian equations—it arises as a \emph{confluent limit} of a Fuchsian equation with four regular singularities, namely the Heun equation. The structure of its singularities (two regular and one irregular) and its relation to isomonodromic deformations connect it conceptually to Riemann’s program of classifying differential equations via their singularity and monodromy structure. In this way, the spheroidal equation exemplifies the far-reaching impact of Riemann's vision beyond the hypergeometric case.} It arises from separation of variables in the computation of the spectrum of the Laplacian on the solid body given by a prolate spheroid, \ie  an ellipsoid elongated in the direction of its axis of revolution.
 \begin{figure}[h]
    \centering
    \begin{minipage}{0.49\textwidth}
        \centering
        \includegraphics[width=0.45\linewidth, height=0.35\textheight]{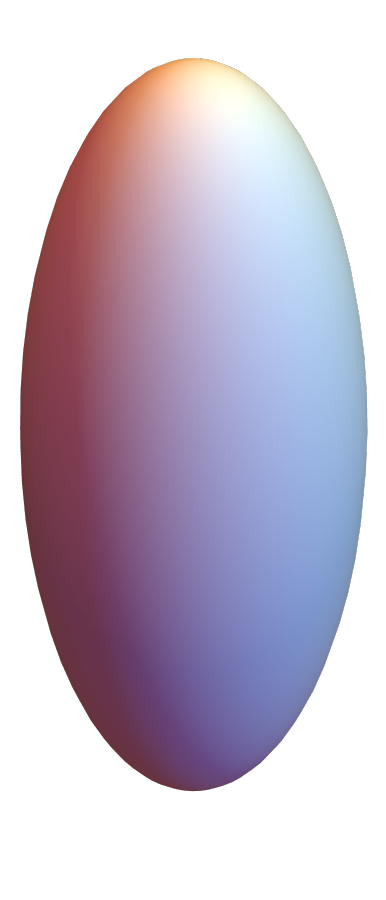}
        \caption{Prolate spheroid}
        \label{fig:figure1}
    \end{minipage}\hfill
    \begin{minipage}{0.49\textwidth}
        \centering
        \includegraphics[width=0.4\linewidth, height=0.3\textheight]{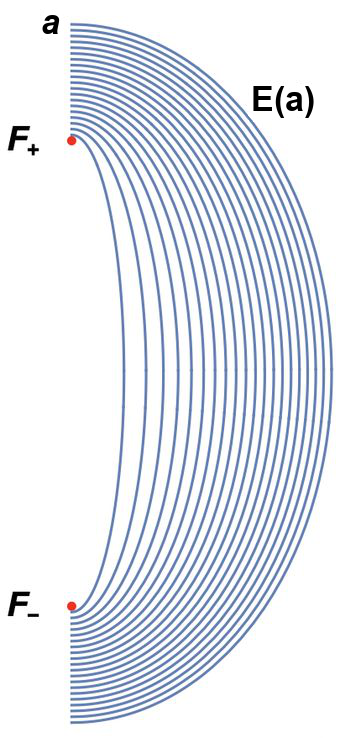}
        \caption{Prolate coordinates}
        \label{fig:figure2}
    \end{minipage}
\end{figure}

In order to compute the Laplacian on the solid ellipsoid one uses the prolate coordinate system 
$$
x=\sqrt{\left(a^2-1\right) \left(1-b^2\right)} \cos (c)
, \ \ 
y=\sqrt{\left(a^2-1\right) \left(1-b^2\right)} \sin (c)
, \ \
z=ab,
$$
which corresponds to the confocal ellipses $E(a)$, with focal distance 2, and sum of distances to the foci $F_\pm$ equal to $2a$. Then the Laplacian $\Delta$ takes the following form 
$$
\Delta=(a^2-b^2)^{-1}\left( \partial_a(a^2-1)\partial_a +\partial_b(1-b^2)\partial_b\right)
+(a^2-1)^{-1}(1-b^2)^{-1}\partial_c^2
$$
and one finds that there is separation of variables while the search for  rotation-invariant eigenfunctions reduces to the spectral analysis of the prolate wave operator \eqref{wop}, using the equality
$$
(a^2-b^2)(\Delta+k^2)= \partial_a(a^2-1)\partial_a +\partial_b(1-b^2)\partial_b
+k^2 (a^2-b^2).
$$

   The critical problem for David Slepian and his collaborators was to maximize information transmitted within a given bandwidth over a limited time, which is crucial for efficient communication systems.  Slepian, along with Henry Landau and H. O. Pollak, began exploring mathematical techniques that could optimize the transmission of signals given constraints on time and bandwidth. Their work focused on finding the mathematical functions that would allow for the most efficient transmission of data under these limitations. The linkage of the mathematical theory they developed to practical applications in signal processing stands as a testament to the role of deep mathematical research in driving technological progress. 
 In their paper\footnote{ D.~Slepian, H.~Pollak, \emph{Prolate Spheroidal Wave Functions, Fourier Analysis and Uncertainty~I}, The Bell System Technical Journal 40 (1961), 43-63.}  D.~Slepian and  H.~Pollak  showed that the compression $P_\lambda\mathbb{F}_{e_{\mathbb{R}}}P_\lambda$ of the Fourier transform $\mathbb{F}_{e_{\mathbb{R}}}$ by the projection $P_\lambda$ of the Hilbert space $L^2(\R)$ on the subspace of functions with support in the interval $[-\lambda, \lambda]$ commutes with the second-order differential operator given by \eqref{wop}. It follows then that this differential operator commutes on even functions with the operator
 $$
P_\lambda\,\cos(\alpha_\lambda)^2= P_\lambda\widehat P_\lambda P_\lambda=P_\lambda \mathbb{F}_{e_{\mathbb{R}}}P_\lambda\mathbb{F}_{e_{\mathbb{R}}}P_\lambda=\left(P_\lambda\mathbb{F}_{e_{\mathbb{R}}}P_\lambda\right)^2
 $$
and this allows one to determine the angle operator $\alpha_\lambda$ between   the projections $P_\lambda$ and $\widehat P_\lambda$. In order to explain geometrically the relation of these projections with the prolate wave operator \eqref{wop}, we use the semiclassical picture.
The projections $P_\lambda$ and $\widehat P_\lambda$ correspond to the subsets of the $(q,p)$ plane 
$$
P_\lambda=\{(q,p)\mid \vert q\vert \leq \lambda\}, \  \widehat P_\lambda= \{(q,p)\mid \vert p\vert \leq \lambda\}.
$$
The boundary of these subsets consists of four lines $q=\pm \lambda$, $p=\pm \lambda$. 
The equation of the union of the four lines is $H_{\lambda}(p, q)=0$ where 
$H_{\lambda}(p, q)=\left(p^2-\lambda^2\right)\left(q^2-\lambda^2\right)$. The symbol of the operator $\mathbf{W}_\lambda$ is $$\cW_\lambda=-4 \pi^2 H_{\lambda}+4 \pi^2 \lambda^4.$$	

\begin{figure}[h]
    \centering
    \begin{minipage}{0.49\textwidth}
        \centering
        \includegraphics[width=0.83\linewidth, height=0.3\textheight]{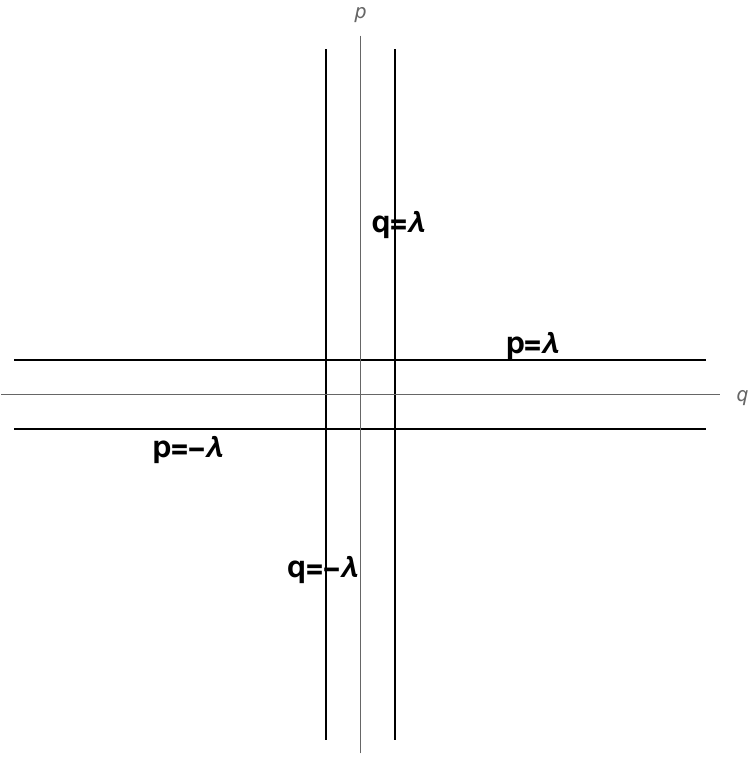}
        \caption{The four  lines bounding $\{(q,p)\mid \vert q\vert \leq \lambda\}$ and $\{(q,p)\mid \vert p\vert \leq \lambda\}$.}
        \label{fig:fourlines}
    \end{minipage}\hfill
    \begin{minipage}{0.49\textwidth}
        \centering
        \includegraphics[width=0.8\linewidth, height=0.3\textheight]{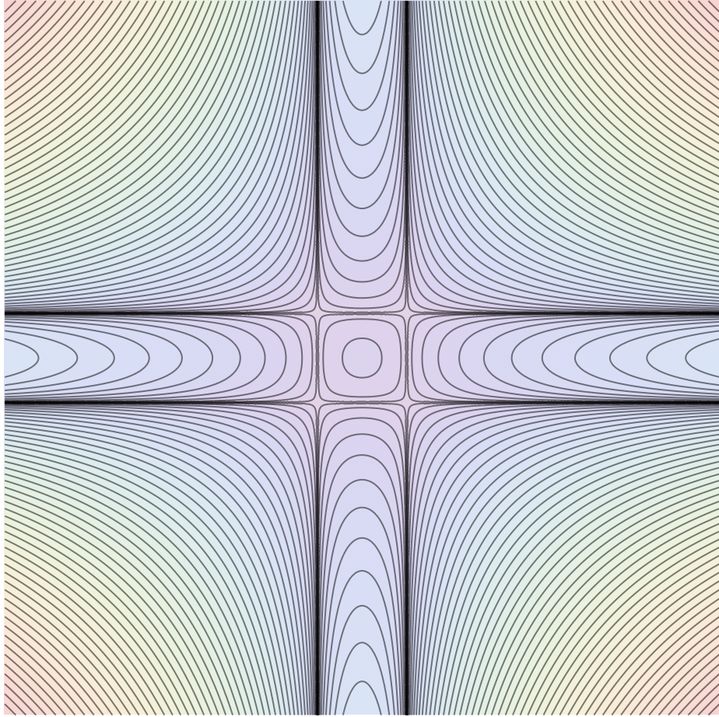}
        \caption{The flow lines of the Hamiltonian flow of $H_{\lambda}(p, q)=\left(p^2-\lambda^2\right)\left(q^2-\lambda^2\right)$}
        \label{fig:flowlines}
    \end{minipage}
\end{figure}
The geometric reason for the commutation of the prolate wave operator with the projections $P_\lambda$ and $\widehat P_\lambda$ is that the Hamiltonian flow associated to its symbol $\cW_\lambda=-4 \pi^2 H_{\lambda}+4 \pi^2 \lambda^4$ leaves globally invariant each of the nine regions given by the connected components of the complement of the four lines defined by $H_\lambda(q,p)=0.$  This follows  because  the Hamiltonian flow preserves this level set. 
 
When restricted to $L^2([-\lambda, \lambda])$ the densely defined operator $\mathbf{W}_\lambda$ with suitable boundary conditions  is selfadjoint and positive. Since it commutes with the angle operator 
it allows one to diagonalize the latter, and  the eigenfunctions associated to the minuscule eigenvalues of the angle operator are optimal for signal transmission with band limits given by $\lambda$. They are\footnote{Restricting to even functions.}  the prolate spheroidal wave functions $
\psi_{m, \lambda}(x)$ for $ m \leq \nu\left(\lambda^2\right) \sim 2 \lambda^2.$

\section{The two regimes of the Weil quadratic form}\label{tworegimes}
The minuscule eigenvalues of the operators $A_\lambda^\pm$ of \eqref{defnal}, and their relation with the prolate spheroidal wave functions described in Section \ref{sectspheroidal}, were first observed experimentally. They are now understood much more precisely\footnote{R.~Andrews, A.~Connes, A.~La Gatta, {\it The uncertainty operator, the Weil ground state and the zeros of zeta: a numerical study and conditional positivity of the Weil quadratic form}, arXiv:2611.13129, and A.~Connes, D.~Kastoris, {\it On eigenvalues of the Weil quadratic form}, arXiv:2612.11934. All the statements of this section are taken from these two papers.}. The picture which emerges, partly proved and partly supported by extensive computations, is that the quadratic form $QW_\lambda$ has two regimes: a finite-dimensional one, of dimension $\sim 2\lambda^2$, in which it is minuscule and governed by the prolate functions, and an infinite-dimensional one in which it is strictly positive and whose origin is the Sonin space. This description of $QW_\lambda$ is of interest independently of the status of the Riemann hypothesis, and we shall say in each case what is proved, what is proved assuming RH, and what is at present only computed.

\subsection*{The uncertainty operator}
We work in the Hilbert space $L^2(\mathbb{R})^{\text{ev}}$ of square-integrable even functions, with the projections $P_\lambda$ and $\widehat{P}_\lambda$ of Section \ref{sectspheroidal}. The {\it time-frequency uncertainty operator} is
\begin{equation}\label{uncertop}
U_\lambda:=2-P_\lambda-\widehat{P}_\lambda=(1-P_\lambda)+(1-\widehat{P}_\lambda).
\end{equation}
It measures the failure of a function to be simultaneously supported in $[-\lambda,\lambda]$ and band-limited to $[-\lambda,\lambda]$. For $n$ even, let $h_{n,\lambda}$ be the prolate spheroidal wave function with $n$ zeros in $[-\lambda,\lambda]$, of norm $1$ and extended by $0$ outside that interval; in the notation of Section \ref{sectspheroidal} it is, up to normalization, the function $\psi_{m,\lambda}$ with $n=2m$. Its Fourier transform restricted to $[-\lambda,\lambda]$ is $\chi_n(\lambda)\,h_{n,\lambda}$, where the sign of $\chi_n(\lambda)$ is $(-1)^{n/2}$, and we let
\begin{equation}\label{deltan}
\delta_n(\lambda):=1-\vert\chi_n(\lambda)\vert .
\end{equation}
\begin{theorem*}
For every even $n$ the two-dimensional space spanned by $h_{n,\lambda}$ and its Fourier transform $\widehat{h}_{n,\lambda}$ is invariant under $U_\lambda$, which has there the two eigenvalues $\delta_n(\lambda)$ and $2-\delta_n(\lambda)$, with eigenvectors $h_{n,\lambda}\pm \operatorname{sgn}(\chi_n)\,\widehat{h}_{n,\lambda}$. The orthogonal complement of the sum of these spaces is the Sonin space $\operatorname{Ker}P_\lambda\cap \operatorname{Ker}\widehat{P}_\lambda$, on which $U_\lambda=2$.
\end{theorem*}
The Sonin space, to which we shall come back in Section \ref{sonin}, consists of the even functions which vanish identically on $[-\lambda,\lambda]$ together with their Fourier transform; it is infinite dimensional. Thus the spectrum of $U_\lambda$ below $1$ consists exactly of the simple eigenvalues $\delta_n(\lambda)$, $n$ even, and the corresponding eigenvectors are self-dual for the Fourier transform when $n\equiv 0$ modulo $4$ and anti-self-dual when $n\equiv 2$ modulo $4$. In terms of the angle operator $\alpha_\lambda$ of \eqref{sinalpha} one has $\delta_n=1-\cos\alpha_\lambda$ on the pair of index $n$, so that $\delta_n$ is close to one half of the corresponding eigenvalue of $\sin(\alpha_\lambda)^2$.

The size of the minuscule eigenvalues $\delta_n(\lambda)$ is known from the work of W.~Fuchs\footnote{See Section 2.5 of the first paper cited above, which refers to W.~H.~J.~Fuchs, {\it On the eigenvalues of an integral equation arising in the theory of band-limited signals}, J. Math. Anal. Appl. 9 (1964), 317-330.}: for fixed $n$ and $\lambda\to\infty$,
\begin{equation}\label{fuchsladder}
\delta_n(\lambda)=\frac{2\sqrt{\pi}\,8^n(2\pi)^{n+1/2}}{n!}\,\lambda^{2n+1}e^{-4\pi\lambda^2}\left(1+O(\lambda^{-2})\right),\qquad \frac{\delta_{n+2}(\lambda)}{\delta_n(\lambda)}\sim\frac{256\,\pi^2\lambda^4}{(n+1)(n+2)} .
\end{equation}
These numbers form a ladder, which we call the {\it Fuchs ladder}: all its rungs carry the same exponentially small factor $e^{-4\pi\lambda^2}$, and two consecutive rungs are separated by a factor of the order of $\lambda^4$. The rungs remain exponentially small up to $n\sim 4\lambda^2$, so that each of the two classes $n\equiv 0$ and $n\equiv 2$ modulo $4$ contains about $\lambda^2$ of them. The rest of the spectrum of $U_\lambda$ consists of the eigenvalues $2-\delta_n(\lambda)$ and their common limit $1$, and of the eigenvalue $2$, of infinite multiplicity, on the Sonin space.

\subsection*{The dictionary}
The relation between the exactly solvable operator $U_\lambda$ and the quadratic form $QW_\lambda$ is given by the map $\mathcal{E}$ introduced above, and it rests on the two facts already used there. First, by the Poisson formula, $\mathcal{E}$ intertwines the Fourier transform with the inversion $u\mapsto u^{-1}$. Hence a function $f$ which is close to self-dual gives a function $\mathcal{E}(f)$ which is approximately even under the inversion, while a function close to anti-self-dual gives an approximately odd one: the two classes of $U_\lambda$ correspond to the two operators $A_\lambda^+$ and $A_\lambda^-$,
$$
n\equiv 0 \ \text{modulo}\ 4\ \longleftrightarrow\ A_\lambda^+,\qquad n\equiv 2 \ \text{modulo}\ 4\ \longleftrightarrow\ A_\lambda^- .
$$
Moreover the condition $\widehat{f}(0)=\int f=0$, which is needed for $\mathcal{E}(f)$ to be square integrable, has no counterpart for $U_\lambda$: it forces one to use combinations of prolate functions of zero integral, and this removes the lowest rung, $\delta_0$ or $\delta_2$, in each class. Second, since $\mathcal{E}(f)$ belongs to the radical of the Weil quadratic form, the only obstruction for it to be a null vector of $QW_\lambda$ is its mass outside the interval $[\lambda^{-1},\lambda]$, and this mass is the leakage of $f$ outside the frequency band, which is what $U_\lambda$ measures. One is thus led to compare the $j$-th eigenvalue $\epsilon_\lambda(j)$ of $A_\lambda^+$ with the rung $\delta_{4j}(\lambda)$, and the $j$-th eigenvalue $\epsilon^{\rm odd}_\lambda(j)$ of $A_\lambda^-$ with the rung $\delta_{4j+2}(\lambda)$.

\subsection*{What is proved}
The prolate functions are not smooth at $\pm\lambda$, so that the Poisson formula does not apply to them, and the heuristic argument above has to be made legitimate. This is done by smoothing the two-mode combination of $h_{0,\lambda}$ and $h_{4,\lambda}$ of zero integral with a cutoff function of Gevrey class, and correcting it with two fixed test functions so that the two linear conditions hold exactly, so as to obtain an exact element of the radical of the Weil quadratic form, which is then localized to the interval $[\lambda^{-1},\lambda]$. The outcome is the following upper bound for the smallest eigenvalue $\epsilon_\lambda=\epsilon_\lambda(1)$.
\begin{theorem*}[Connes-Kastoris]
There exists a constant $C<\infty$ such that for all sufficiently large $\lambda$
\begin{equation}\label{ckbound}
\epsilon_\lambda\leq C\,\delta_4(\lambda)\,(\log\lambda)^3 ,\qquad \delta_4(\lambda)\sim\frac{2^{14}\sqrt{2}\,\pi^5}{3}\,\lambda^{9}e^{-4\pi\lambda^2}.
\end{equation}
\end{theorem*}
The same method gives, for every fixed $K$, a constant $C_K$ such that for $j\leq K$ and $\lambda$ large enough
\begin{equation}\label{ckboundj}
\epsilon_\lambda(j)\leq C_K\,\delta_{4j}(\lambda)\,(\log\lambda)^3,\qquad \epsilon^{\rm odd}_\lambda(j)\leq C_K\,\delta_{4j+2}(\lambda)\,(\log\lambda)^3 .
\end{equation}
The fact that the loss with respect to the Fuchs ladder is only a power of $\log\lambda$, and not a power of $\lambda$, is essential, since the rungs of the ladder are themselves separated by powers of $\lambda$. These bounds are one-sided: they are proved without any hypothesis, but by themselves they do not show that the eigenvalues are small in absolute value. Assuming RH, one has $A_\lambda\geq 0$ by \eqref{rhequiv}, so that the eigenvalues in \eqref{ckbound} and \eqref{ckboundj} are squeezed between $0$ and the right-hand sides: in that case their minuscule size is a theorem.

\subsection*{What is computed}
What is not a theorem is the corresponding lower bound, namely that nothing in the spectrum of $QW_\lambda$ is smaller than what the uncertainty operator allows:
\begin{equation}\label{fuchshyp}
c\,\delta_{4j}(\lambda)\leq\epsilon_\lambda(j),\qquad c\,\delta_{4j+2}(\lambda)\leq\epsilon^{\rm odd}_\lambda(j),
\end{equation}
for some constant $c>0$ and for all $\lambda\geq\lambda_0$ and $1\leq j\leq J$, where $\lambda_0$ and $J$ are fixed. Since such a lower bound implies $QW_\lambda\geq 0$, it implies the Riemann hypothesis; it is at present a hypothesis, which has been tested numerically in the range $5\leq\lambda^2\leq 300$. At $\lambda^2=300$ the smallest eigenvalue is of the order of $10^{-1618}$, and the computations require an arithmetic with thousands of digits. They show the following.
\begin{itemize}
\item Across more than $1600$ orders of magnitude the smallest eigenvalue $\epsilon_\lambda(1)$ follows the rung $\delta_4(\lambda)$: the ratio $\epsilon_\lambda(1)/(\delta_4(\lambda)\log\lambda)$ remains between $4.9$ and $8.8$.
\item The gap $\log\epsilon_\lambda(2)-\log\epsilon_\lambda(1)$ agrees with $\log(\delta_8/\delta_4)$ up to a nearly constant offset, between $0.5$ and $0.8$, and $\log\epsilon^{\rm odd}_\lambda(1)-\log\epsilon_\lambda(1)$ agrees with $\log(\delta_6/\delta_4)$ up to an offset between $0.3$ and $0.4$. In particular the smallest eigenvalue of $QW_\lambda$ is simple and even, and it is separated from the next ones by factors of the order of $\lambda^4$ (odd) and $\lambda^8$ (even).
\item The even and odd minuscule eigenvalues interlace, $\epsilon_\lambda(1)<\epsilon^{\rm odd}_\lambda(1)<\epsilon_\lambda(2)<\epsilon^{\rm odd}_\lambda(2)<\cdots$, and there are about $\lambda^2-1$ of them for $A_\lambda^+$ and $\lambda^2-2$ for $A_\lambda^-$. More precisely, below the threshold $10^{-10}$ each of the two operators has exactly one eigenvalue fewer than the number of rungs of the corresponding class, the missing one being the rung removed by the condition $\int f=0$.
\end{itemize}
The same agreement holds for the eigenvectors. The orthogonalization of the images under $\mathcal{E}$ of the combinations of prolate functions of zero integral reproduces every eigenvector of $QW_\lambda$ associated with a minuscule eigenvalue: the sine of the angle between the two is at most $2.6\times 10^{-2}$ for $\lambda^2\leq 50$, and for the eigenvector of the smallest eigenvalue it is $1.9\times 10^{-7}$ at $\lambda^2=150$. Finally, when one restricts $QW_\lambda$ to the orthogonal complement of these $\lambda^2-1$ (even) and $\lambda^2-2$ (odd) prolate vectors and of the even and odd parts of the function $u^{1/2}$ responsible for the pole term, all the minuscule eigenvalues disappear: in the cases computed ($5\leq\lambda^2\leq 50$, $\lambda^2=100$ and $\lambda^2=150$) the smallest remaining eigenvalue $\mu_\lambda$, over both sectors, is of the order of $2/\lambda$, between $0.73$ at $\lambda^2=5$ and $0.19$ at $\lambda^2=150$.

\subsection*{The two regimes}
The picture which emerges is that of a direct sum. On the interval $[\lambda^{-1},\lambda]$ the Weil quadratic form is the sum of
\begin{itemize}
\item a finite-dimensional part, of dimension $\sim 2\lambda^2$, which is very close to the radical of the global Weil quadratic form and which is governed by the Fuchs ladder of the uncertainty operator $U_\lambda$;
\item an infinite-dimensional part on which the form is strictly positive, bounded below by a constant of the order of $2/\lambda$ in the computed range, and whose origin lies in the Sonin space, where $U_\lambda$ takes its maximal value $2$.
\end{itemize}
A first analytical justification of this picture comes from the semilocal trace formula \eqref{weilq} of Section \ref{abstoem}, which expresses $QW_\lambda(f,f)$, for a test function $f$ with support in $[\lambda^{-1},\lambda]$ whose pole terms vanish, as the trace of the scaling action of $f$ against an uncertainty operator on the semilocal adele class space. In that formula the Sonin space contributes positively, and the negative part is carried by the directions which are close to being self-dual or anti-self-dual. Under one quantitative hypothesis on the semilocal cutoff projections, which holds in the archimedean case, one obtains that $QW_\lambda$ is bounded below by an explicit positive constant on the orthogonal complement of an explicit finite-dimensional space. This is only a first step, which is not yet sharp when compared with the computations described above.

\subsection*{The ground state and the zeros of zeta}
This spectral picture sheds light on why the Dirichlet principle applied to $QW_\lambda$, which involves only the primes less than $\lambda^2$, captures the zeros of the Riemann zeta function with the precision reported above. In the limit $\lambda\to\infty$ the prolate functions $h_{n,\lambda}$ converge to the Hermite functions, and the two-mode combination of zero integral converges to a multiple of the self-dual function $\Phi(x)=\frac{\pi}{2}x^2(2\pi x^2-3)e^{-\pi x^2}$. Its image
\begin{equation}\label{thetatarget}
\Psi(u):=\mathcal{E}(\Phi)(u)=u^{1/2}\sum_{n\geq 1}\frac{\pi}{2}\,n^2u^2\left(2\pi n^2u^2-3\right)e^{-\pi n^2u^2}
\end{equation}
has a Mellin transform which is exactly
$$
\int_0^\infty\Psi(u)\,u^s\,d^*u=\frac14\,\xi\left(s+\frac12\right),
$$
where $\xi$ is the Riemann $\xi$ function. Assuming the positivity of $QW_\lambda$ and the lower bounds of \eqref{fuchshyp} for $\epsilon^{\rm odd}_\lambda(1)$ and $\epsilon_\lambda(2)$, one shows that the normalized eigenvector of the smallest eigenvalue of $QW_\lambda$ converges to $\Psi/\Psi(1)$ when $\lambda\to\infty$, in a norm which controls the Mellin transform uniformly on the closed critical strip. Since all the zeros of the Mellin transform of that eigenvector are on the critical line as soon as the smallest eigenvalue is simple, isolated and even, such a convergence would imply RH by Hurwitz's theorem on the zeros of uniform limits of holomorphic functions. One should stress that this is not a proof: the convergence is obtained assuming the positivity of $QW_\lambda$, which is equivalent to the conclusion. What these conditional results show is that the picture is self-consistent, namely that positivity and the Fuchs ladder force the ground state onto a target whose Mellin transform is the Riemann $\xi$ function, and that what is missing is the lower bound \eqref{fuchshyp}.

 \section{Zeros of $L$-functions as an absorption spectrum}\label{absorp}
 
The  non-trivial zeros of $L$-functions with Grossencharacter, and in particular of  the Riemann zeta function,   appear naturally as an absorption spectrum of the scaling action on the adele class space. Indeed,  direct access to these zeros is provided by functional analysis and shows that there is no need to define the $L$-functions or $\zeta(z)$ and their analytic continuation in order to obtain a conceptual understanding of their zeros. The idea is to investigate the inclusion 
\begin{equation}\label{inclusion}
C_\Q=\Q^\times\backslash \A_\Q^*\subset\Q^\times\backslash \A_\Q 
\end{equation}
of the idele class group $C_\Q$, \ie the quotient of the group $ \A_\Q^*={\rm GL}_1(\A_\Q )$ of ideles, in the adele class space  $Y_\Q=\Q^\times\backslash \A_\Q$. The functional analysis of this inclusion reveals the zeros of all $L$-functions with Grossencharacter, and we shall explain below in Section \ref{sectjac} the geometric meaning of the adele class space  $Y_\Q=\Q^\times\backslash \A_\Q$ and its deep relation, as a universal Jacobian, with the spectrum $\Spec\,\Z$ of the ring $\Z$ of integers.
\subsection{Zeros of zeta as an absorption spectrum} \label{absorp1}
In order to specialize  to  the zeros of the Riemann zeta function, we concentrate on the further quotient of the adele class space by the compact group $\widehat \Z^*\subset C_\Q$ of idele classes of modulus one. The above inclusion then reduces to 
\begin{equation}\label{inclusion1}
C_\Q/{\widehat \Z^*}=\R_+^*\subset\Q^\times\backslash \A_\Q /{\widehat \Z^*}=X_\Q.
\end{equation}
This inclusion is similar to the dense inclusion $\{\eta\}\subset \Spec\,\Z$ of the generic point $\eta$ of $\Spec\,\Z$: it is the dense inclusion of the generic orbit of the action of  $\R_+^*$ on $X_\Q$. The functional analysis of the inclusion \eqref{inclusion1} is performed using function spaces and thus reverses the arrows. It gives a linear map 
\begin{equation}\label{inclusion2}
\cE:\cS(X_\Q)_0\to \cS(\R_+^*),
\end{equation}
where the function spaces are suitable Schwartz spaces, while the noncommutative nature of $X_\Q$ requires care. The  space $\cS(X_\Q)_0$ is the space of coinvariants of the Schwartz  functions $f$ on $\A_\Q /{\widehat \Z^*}$ for the action of $\Q^\times$, \ie their quotient by the linear span of the differences $f-f(q\,\cdot)$, $q\in\Q^\times$, and the subscript indicates that one imposes the two conditions  $f(0)=0$ and $\widehat f( 0)=0$. The map $\cE$ is best understood at the conceptual level as the natural map in Hochschild homology of the algebras involved. 

\medskip 

{\bf Theorem.} {\it The set  $\mathcal Z\subset \C$ of non-trivial zeros of the Riemann zeta function appears as the spectrum of the action of $\R_+^*$ on the cokernel of the map $\cE$ of \eqref{inclusion2}. }

\medskip 

The striking fact about this theorem is that, first of all, one doesn't need to define the Riemann zeta function or its analytic continuation in order to obtain access to  its non-trivial zeros. 
Furthermore, this construction at the functional-analytic level is conceptual in the sense that, when formulated at the level of Hochschild homology, it expresses the interrelation between two natural spaces:  the space $X_\Q$, and inside this space, the dense subspace given by the generic orbit $\eta\simeq \R_+^*\subset X_\Q$. The two linear conditions $f(0)=0$ and $\widehat f( 0)=0$ are of weight $0$ and $1$ for the action of $ \R_+^*$ and are expressed as one-dimensional  terms $H^0$ and $H^2$ in the formal equality 
$$
\cS(X_\Q)\ominus H^0\ominus H^2= \cS(\R_+^*)\ominus \cS(\mathcal Z).
$$
In fact we shall denote the function space $\cS(\mathcal Z)$ of functions on $\mathcal Z$ as $H^1$, with RH meaning that it is of weight $1/2$. We can now rewrite the above formal equality as 
\begin{equation}\label{inclusion3}
\cS(X_\Q)\ominus \cS(\R_+^*)=H^0\ominus H^1\oplus H^2,
\end{equation}
which is the analogue of the Lefschetz formula expressing the fixed points of the scaling action in the complement of the generic orbit in  $X_\Q$.\newline
The trace of the action $\theta$ of $\R_+^*$ on the right-hand side of \eqref{inclusion3} is computed by the Riemann-Weil explicit formula, which gives, for a test function $h$ with compact support, the sum
\begin{equation}\label{inclusion4} 
\Tr (\theta(h)\vert \left(H^0\ominus H^1\oplus H^2\right))=\sum_{v }  W_v(F),
\end{equation}
where $F(u):=u^{1/2}h(u)$, the sum is over all the places of the field $\Q$, \ie the archimedean place $\infty$ and the primes, and the $W_v(F)$ were defined above in \eqref{archcomp} and \eqref{nonarchcomp}; with this $F$ they give, term by term, the right-hand side of \eqref{explicitform0} for $\phi=h$. The subtle distribution determined by the finite part (in Hadamard's sense) $W_\infty(F)$ contributes to the complexity of the problem. We shall explain how this challenge can be addressed in Section \ref{sectsemi}. We now explain the geometric meaning of the adele class space.

\subsection{The space $X_\Q$ as the Picard monoid of $\overline{\Spec\,\Z}$}\label{sectjac}
In the general case of $L$-functions with Grossencharacter, one deals in a similar manner with the trace of  the action of the idele class group $C_\Q$ on the adele class space $Y_\Q$. The Riemann-Weil explicit formulas for $L$-functions acquire geometric meaning and the contributions of the places of $\Q$ to the trace formula involve the canonical inclusion  ${\rm GL}_1(\Q_v)\subset C_\Q$ associated to the local fields $\Q_v$, obtained using the ideles $j$ all of whose  components are $j_w=1$ for $w\neq v$. This subgroup ${\rm GL}_1(\Q_v)\subset C_\Q$ is the isotropy group of adele classes with vanishing component at $v$,  $a_v=0$, all other finite components $a_w\in \Z_w^*$ and, when $v$ is finite, $a_\infty\neq0$. Let $\mathcal Y_v\subset Y_\Q$ be defined this way and $\widetilde{\Spec\,\Z}:=\bigcup \mathcal Y_v\cup C_\Q\subset Y_\Q$. Then this defines a covering $\pi:\widetilde{\Spec\,\Z}\to \overline{\Spec\,\Z}$ which governs the geometric contributions to the trace formula. By construction $\widetilde{\Spec\,\Z}\subset Y_\Q$. The geometric understanding of this subset\footnote{A.~Connes and C.~Consani, On the Jacobian of $\overline{\Spec\,\Z}$, arXiv:2602.15941.} is provided by the next theorem. The usual notion of divisor on $\Spec\,\Z$   is given by assigning to each prime $p$ a multiplicity $n_p\in \Z$ in such a way that $n_p=0$ except for finitely many $p$. All such divisors are principal, meaning that there exists a rational number $r=\prod p^{n_p}$ whose $p$-adic valuations fulfill $v_p(r)=n_p$ for all $p$. This shows that the usual definition of the Jacobian gives a trivial result. This usual notion of divisor is adapted for $\overline{\Spec\,\Z}$ to obtain the Jacobian $\operatorname{Jac} (\overline{\Spec\,\Z})$, allowing the infinite value for $n_p$ and a value $n_\infty\in \{0,\infty\}$, and removing the condition of finite support. Thus for $D=(n_v)_{v\in \Sigma_\Q}$, where $\Sigma_\Q$ is the set of places of $\Q$, the primes and $\infty$:
\begin{enumerate}
    \item One has $n_p \in \Z \cup \{+\infty\}$ for any finite prime $p.$
    \item  The set of primes $\{ p \mid n_p < 0 \}$ is finite.
    \item One has $n_\infty\in \{0,\infty\}.$
\end{enumerate}
Each divisor $D$ defines a subgroup $H_D$ of $\Q$ by the equality 
$$
H_D = \{ x \in \Q \mid v_p(x) \ge -n_p \text{ for all primes } p \}
$$
and one shows that, ignoring the value of $n_\infty$, one obtains in this manner a canonical classification of rank-one groups abstractly isomorphic to subgroups of $\Q$, by divisor classes. Moreover the sum of divisor classes corresponds to the tensor product of the groups.
For a rational number  $r=\pm\prod p^{n_p}$ the associated principal divisor is extended by $n_\infty =0$. The addition of the components turns divisors into a monoid and the addition makes sense on the quotient  by principal divisors. One obtains in this way the monoid $ \operatorname{Jac} (\overline{\Spec\,\Z}) $ and a canonical map $\Theta: \overline{\Spec\,\Z}\to  \operatorname{Jac} (\overline{\Spec\,\Z}) $ which assigns to a place $v$ the divisor which is $\infty$ at $v$ and $0$ elsewhere, and sends the generic point to the class of the zero divisor. 

\medskip 

{\bf Theorem.} {\it The inclusion $\widetilde{\Spec\,\Z}\subset Y_\Q$  is the analogue of the Abel-Jacobi map from a curve to its Jacobian. One has the pullback diagram:
%\begin{Large}
\begin{equation}\label{pullb}\begin{CD}
\widetilde{\Spec\,\Z}\  \  \  & \overset{\tilde\Theta}{\longrightarrow}&  Y_\Q   \\
\downarrow \pi&      &\downarrow /C_\Q\\
\overline{\Spec\,\Z}\  \  \  & \overset{\Theta}{\longrightarrow} &\  \operatorname{Jac} (\overline{\Spec\,\Z}) \\
\end{CD}
\end{equation}
%\end{Large}
where the right vertical arrow is the quotient by the action of $C_\Q$ on $Y_\Q$ and is a morphism of monoids.

 }

\medskip 
The diagram \eqref{pullb} is the analogue of the construction of the \'etale covers of a curve $C$ over a finite field $\F_q$ obtained by pulling back, using the Abel-Jacobi map, the covering of the Jacobian $J(C)$ given by the quotient of $J(C)$ by the subgroup $J(C)[\ell^n]$ of $\ell^n$ torsion, where $\ell$ is a prime distinct from the characteristic. In this classical case this construction gives abelian \'etale covers of $C$ and the Galois action is given by translations in $J(C)$ by the subgroup $J(C)[\ell^n]$. In our case the adele class space $Y_\Q$ plays the role of a universal cover, and its natural monoid structure coming from the product of adeles allows one to understand the action of the idele class group $C_\Q$ as translations in this universal Jacobian.

 In the diagram  \eqref{pullb},  the vertical quotient map $Y_\Q \to \operatorname{Jac} (\overline{\Spec\,\Z})$ associates to an adele $a=(a_v)$ the class of the divisor which at a finite prime $p$ has the value $n_p=v_p(a_p)$ while for $p=\infty$ the valuation of the component $a_\infty$ is $\infty$ when  $a_\infty=0$ and is $0$ otherwise. 
There is a natural Galois correspondence between closed subgroups of the idele class group $C_\Q$ and intermediate abelian covers of $\operatorname{Jac} (\overline{\Spec\,\Z})$ and of $\overline{\Spec\,\Z}$ (by pullback). In particular the covering $X_\Q$ involved in the zeros of zeta corresponds to the compact subgroup of $C_\Q$ that is the kernel of the module. The quotient group $\R_+^*$ is the scaling group acting on $X_\Q$. A key result is the geometric interpretation of the adelic space $X_\Q$ as the moduli space of torsion-free rank-one groups endowed with a semi-norm, generalizing the notion of metrized line bundle in Arakelov geometry. This moduli space is the Picard monoid $\operatorname{Pic}(\overline{\Spec\,\Z})$ of the title and, as in Chapter \ref{Galois}, $\operatorname{Jac}(\overline{\Spec\,\Z})=\operatorname{Pic}(\overline{\Spec\,\Z})/\R_+^*\cong X_\Q/\R_+^*$. Similarly the adele class space $Y_\Q$ appears as the moduli space of framed divisors.

\subsection{The semilocal trace formula}\label{sectsemi}
In order to obtain a geometric understanding of \eqref{inclusion4} and in fact a direct proof, one first notices that the functional analysis focuses on the locally compact rings  
\[
\A_S = \prod_{v \in S} \Q_v, 
\]
which are {\em finite} products of the local fields $\Q_v$ over a finite set $S$ of places containing the archimedean place $\infty$. This follows since 
the function space associated with $ X_\mathbb{Q}$  is represented as a crossed product and consists of functions defined on the adeles, specifically belonging to the Bruhat-Schwartz space. These functions are characterized by their non-trivial dependence on only finitely many places. In other words one  replaces the infinite product involved in the construction of adeles by a finite product of the local fields $\Q_v$. All the ingredients of the global case  have a natural  analogue in this ``semilocal" framework. The semilocal version of the group $\Q^\times$ is the group $\Z_S^\times$ of invertible elements in the ring $\Z_S$, where each prime $p\in S$ has been inverted.  One thus obtains  the analogues of the global Bruhat-Schwartz algebra $\cS( \A)$ and of its crossed product by $\Q^\times$,
\begin{equation}\label{semiloc1} 
\cS(\A_{S}), \  \  \cS(\A_{S})\rtimes \Z_S^\times.
\end{equation}
The non-empty open subsets of the topological space $\Spec\,\Z$ are the complements of finite sets of primes and it is a remarkable fact that the semilocal algebras \eqref{semiloc1} form sheaves of algebras over $\Spec\,\Z$.  One obtains two sheaves ${\mathscr{O} }$ and  ${\mathscr{O} }\rtimes \mathbf{G}_m$ on $\Spec\,\Z$ such that for any finite set of places $S\ni \infty$ one has
\begin{equation}\label{semiloc2} 
{\mathscr{O} }(S^c)=\cS(\A_{S}), \  \  \left({\mathscr{O} }\rtimes \mathbf{G}_m\right)(S^c)= \cS(\A_{S})\rtimes \Z_S^\times.
\end{equation} 
Thus the sections of these sheaves on open sets in  $\Spec\,\Z$ fully encapsulate the semilocal framework, and one finds that the global algebras are simply given by the stalks of these sheaves at the generic point of  $\Spec\,\Z$. \newline
The key advantage of the semilocal framework is that for a finite product of local fields the Haar measures of the additive and multiplicative groups are comparable, a fact which fails at the global level. Using this fact one obtains a natural Hilbert space $L^2( \Z_S^\times\backslash \A_{S})$  of $0$-forms (which admits a Hochschild homological interpretation). 
  One then investigates the action $\theta$  of the semilocal idele class group $C_{\Q,S}=\Z_S^\times\backslash \A_{S}^\times$ on the well-defined Hilbert space $L^2( \Z_S^\times\backslash \A_{S})$.
    \begin{equation}\label{scalingS}
(\theta(u) \, \xi) (a) = \xi (u^{-1} a), \ \ \  \forall
a \in  \Z_S^\times\backslash \A_{S}, \ \forall \xi\in L^2( \Z_S^\times\backslash \A_{S}).
\end{equation}
The local-to-global inclusions of the multiplicative groups  $\Q_v^*\subset C_\Q$ of the local fields $\Q_v$ in the idele class group continue to make sense in the semilocal case and give, for $v\in S$, canonical maps from $\Q^*_v$ to $C_{\Q,S}$, which are inclusions as soon as $S$ has two places; below, $\Q^*_v$ stands for the image of $\Q^*_v$ in $C_{\Q,S}$.

In  order to obtain a finite trace, one  performs a cutoff in phase space, \ie by limiting both $p$ and $q$ to absolute value $\leq \lambda$.  To be more precise, let $P_\lambda$ be the projection, in the Hilbert space $L^2( \Z_S^\times\backslash \A_{S})$, onto  the subspace of functions which vanish for  $\vert a\vert >\lambda$, and $\widehat{P}_\lambda$ its conjugate by the Fourier transform. The projections $P_\lambda$ and $\widehat{P}_\lambda$  are the semilocal versions of the key ingredients of the seminal work of Slepian and Pollak discussed  in Section \ref{sectspheroidal}.\newline The cutoff  is achieved by the operator $R_\lambda = \widehat P_\lambda  P_\lambda$, where $ P_\lambda$ effects the cutoff $\vert q\vert \leq \lambda$ and $\widehat P_\lambda$ effects the cutoff $\vert p\vert \leq \lambda$. In the ``negative" version, the semilocal trace formula expresses the trace of the cutoff scaling action as follows, for $h$ a test function with compact support on $C_{\Q,S}$ and $\theta(h):=\int h(u)\theta(u)d^*u$,
\begin{equation}\label{semilocTrace}
\Tr (\theta(h)R_\lambda) = 2h (1) \log \lambda + \sum_{v \in S}
\int'_{\Q^*_v} \frac{h(u^{-1}) }{ \vert 1-u \vert} \, d^* u + o(1).
\end{equation}
This is the original formulation of the semilocal trace formula\footnote{A. Connes, Trace formula in noncommutative geometry and the zeros of the Riemann zeta function. Selecta Math. (N.S.) 5 (1999), no. 1, 29-106.}. It shows, when applied to test functions $h$ which only depend on the module $\vert u\vert$ of $u\in  C_{\Q,S}$, what is expected by combining \eqref{inclusion3} with \eqref{inclusion4}. The divergent term $2h (1) \log \lambda$ signals the presence of the white light coming from the (trace of the) regular representation. The semilocal trace formula can be used to get a geometric proof of the Riemann-Weil explicit formula\footnote{R. Meyer, On a representation of the idele class group related to primes and zeros of $L$-functions. Duke Math. J. Vol. 127 (2005), no. 3, 519-595.}. One obtains in this way a picture of $Z$ as a ``negative" and the next step is to obtain a positive picture by performing the second step of the development process used in photography discussed below in Section \ref{photo}. 

\begin{center}
\includegraphics[scale=1]{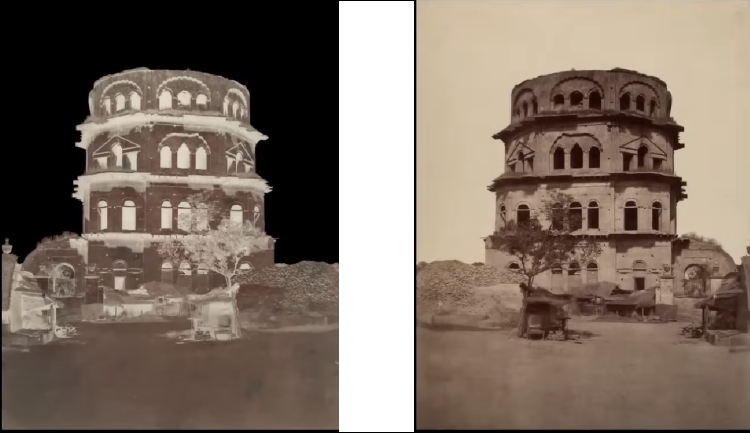}\\
\smallskip
A paper negative and its positive print.
\end{center}

\section{Photography: Negative $\to$ Positive}\label{photo}

To understand the positive version of the trace formula it is best to take the analogy with the two-step photography process: developing the negative, printing the positive.  Photography began in the early 19th century with the efforts of French inventor Nicéphore Niépce.
	 In  1827, Niépce created what is widely regarded as the first photograph, a blurry but recognizable image of a courtyard taken from his window. He used a process he called heliography, which involved coating a pewter plate with  bitumen of Judea (a light-sensitive substance).
	 Niépce’s technique required extremely long exposure times, lasting at least eight hours, perhaps several days, making it impractical for most purposes. However, his invention paved the way for future developments in capturing images.
 Niépce partnered with another Frenchman, Louis Daguerre, in the 1820s to improve the photographic process. After Niépce’s death, Daguerre continued their work, seeking a faster and more effective method.
 Daguerre developed the daguerreotype process, which used a silver-coated copper plate sensitized with iodine vapor. Exposure times were shorter than Niépce’s, though still several minutes.
	 In 1839, the French government acquired the rights to Daguerre’s invention and made it publicly available, marking the first widely accessible form of photography. The daguerreotype became immensely popular, especially for portraiture, due to its clarity and detail, though it produced only a single unique image without a reproducible negative.
 Meanwhile, in England, William Henry Fox Talbot independently developed his own photographic process. Unlike Daguerre's method, Talbot’s method produced a negative image on paper, allowing for multiple positive prints.
In 1841, Talbot introduced the calotype (or talbotype) process, which used paper coated with silver iodide. After exposure, the latent image was developed using gallic acid, significantly reducing exposure times.
	 Talbot’s calotype introduced the concept of the negative-positive process that underlies modern photography. By creating a reproducible negative, Talbot enabled photographers to make multiple copies of the same image, setting his process apart from the one-time image of the daguerreotype.
	
 This two-step process became foundational to photography and underpins modern photographic processes:
\begin{enumerate}
\item {\bf Developing the Negative}: After a photograph is taken, the exposed film or plate, which contains a latent image, is treated with chemicals in a darkroom. This step converts the latent image into a visible negative, where the brightest parts of the original scene appear darkest, and the darkest parts appear lightest.
\item  {\bf Printing the Positive}: The developed negative is then used to project an image onto photographic paper, again using a controlled light source. The paper is treated with similar chemicals to develop a positive image. In this final image, the tones are reversed back to their original order: bright areas in the scene are light on the print, and dark areas are dark, producing a true-to-life representation of the original scene.
\end{enumerate}
\section{Absorption $\to$ Emission}\label{abstoem}

In order to obtain a ``positive" picture of the zeros $Z$ of zeta, from the  negative one presented in Section \ref{absorp}, we shall subtract the  negative picture from the white light. This leads to another version of the trace formula \eqref{semilocTrace} in which the limiting process of the  cutoff parameter $\lambda\to \infty$ is eliminated.
The semilocal trace formula provides, for each finite set $S$ of places, a Hilbert space theoretic framework in which the Weil
quadratic form $Q(f):=R(f*f^*)$ becomes the trace of a simple operator-theoretic expression, thus providing a natural ground for exploration in order to
attack RH. \newline
In order to explain geometrically this process of subtraction from the white light, we shall take the simplest case where 
 the finite set $S$ of places is the single archimedean place. We shall use the semiclassical description of the operators involved. We only deal with the archimedean place and the corresponding classical mechanical system with phase space $T^*\R$, the cotangent
bundle of the real line, and classical 
Hamiltonian  $h(q,p)$ that
generates the group of scaling transformations. More precisely, we
consider the product $\R \times \hat\R$ of the additive group $\R$
by its dual group $\hat\R$ and we use the bicharacter
\begin{equation}\label{alphachar}
e_\R (p,q) = \exp (-2\pi i pq)
\end{equation}
to identify $\hat\R$ with $\R$. In this notation
$\frac{\partial}{\partial q}$ corresponds to $-2\pi ip$ and the
generator $i q \, \frac{\partial}{\partial q}$ of the scaling
transformations corresponds to $2\pi q p$. Thus, the Hamiltonian\index{Hamiltonian}
$h(q,p)$ is of the form
\begin{equation}\label{scalehpq}
 h (q, p) =  2\pi q p \, .
\end{equation}
The canonical symplectic form
\begin{equation}\label{symp}
\omega = \, dp \wedge dq
\end{equation}
is the product of the Haar measure on $\R$ by the dual Haar measure. We let $T^*$ denote the quotient of $\R \times \hat\R$ by the discrete
symmetry $(p,q) \mapsto (-p,-q)$. We describe the portions of this phase space in the first quadrant  limited by the bound $ h (q, p) \leq E$.

\begin{center}
\includegraphics[scale=0.3]{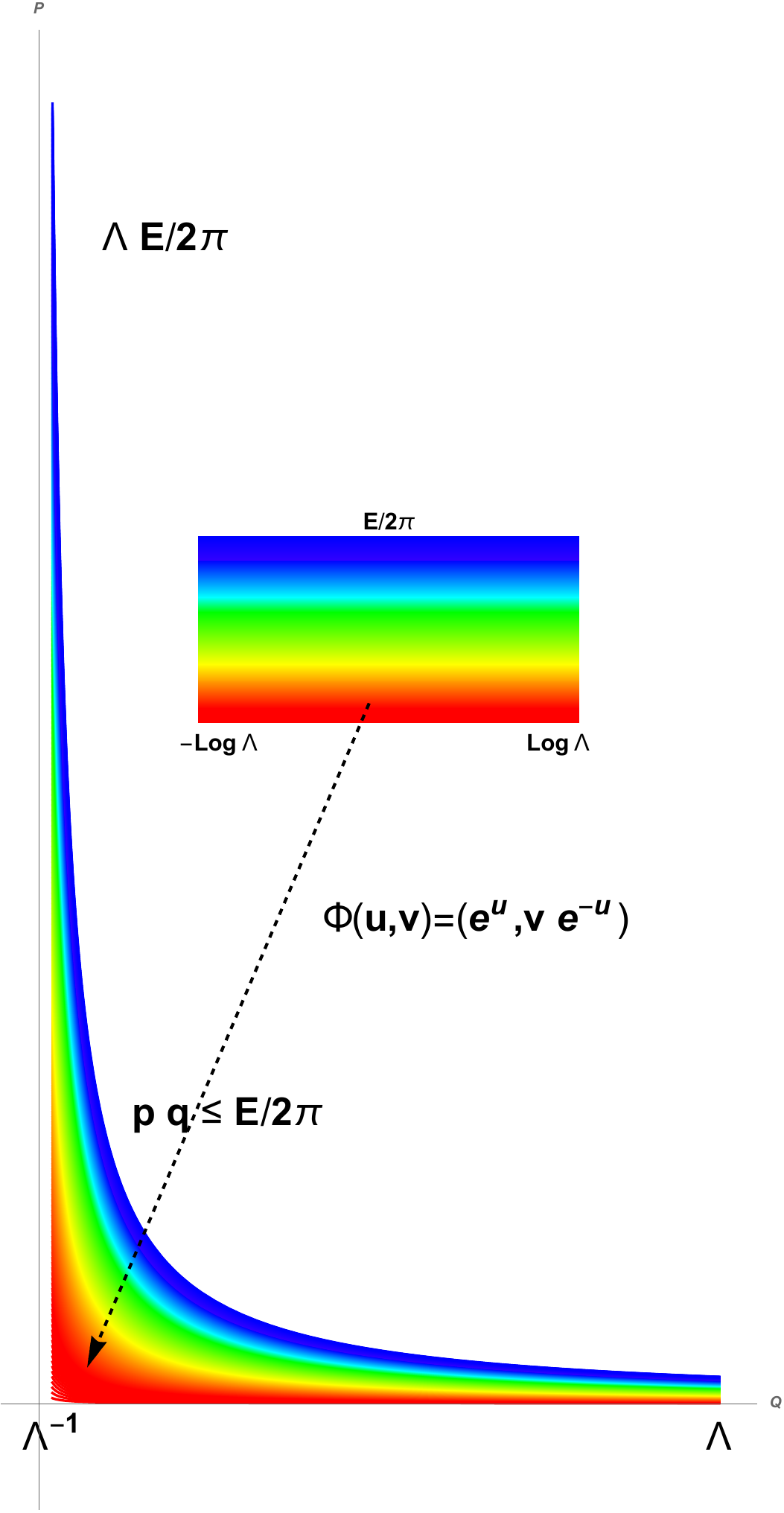}\\
\smallskip
($\Lambda$ stands for $\lambda$)
\end{center}
 
\medskip
\begin{center}
\includegraphics[scale=0.5]{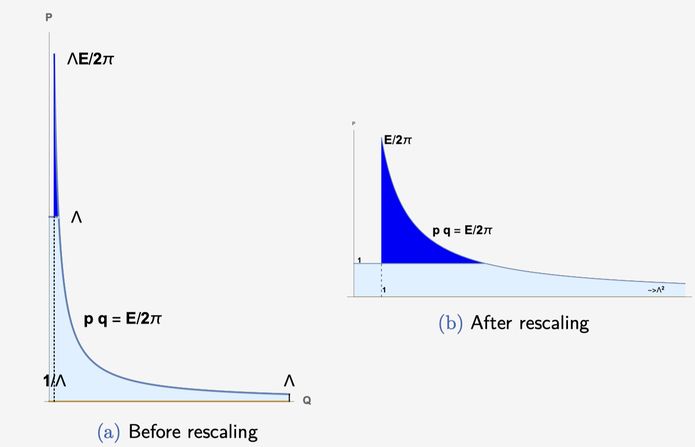}\\
\smallskip
($\Lambda$ stands for $\lambda$)\\
\medskip
\end{center}
When one performs this subtraction and rescales suitably by $\lambda$, one finds that one can  easily  take the limit as  $\lambda \to \infty$.  One then writes the semilocal trace formula using the projection $P_\lambda$, its conjugate $\widehat P_\lambda$ under the semilocal Fourier transform and the orthogonal projection $\mathbf S_\lambda$ onto the semilocal Sonin space\footnote{Explained below in Section \ref{sonin}.} $\operatorname{Ker}P_\lambda\cap\operatorname{Ker}\widehat P_\lambda$ of $L^2( \Z_S^\times\backslash \A_{S})$, as follows using the scaling action\footnote{Normalized to be unitary.} $\vartheta$, up to a term in $2\log \lambda \, \langle f\mid g\rangle $ to be added to the right-hand side,
\begin{equation}\label{weilq}
 		-\sum_{v\in S}W_v(f*g^*)=\Tr\left(\vartheta(f)\left(\mathbf S_\lambda+P_\lambda\vee \widehat P_\lambda-P_\lambda-\widehat P_\lambda\right)	\vartheta(g)^*	\right). 	\end{equation}
 		Comparing with the Riemann-Weil explicit formula, one needs to take care of  the terms involving $\widehat f(\pm i/2)$. When restricting to the even or odd subspaces of test functions fulfilling $f(u^{-1})=\pm f(u)$, one needs only one linear condition.  The next section explains the origin of the name Sonin spaces in the local case of the archimedean place.
		\section{Sonin spaces} \label{sonin} 
	Nikolay Yakovlevich Sonin (1849-1915) was a significant Russian mathematician of the late 19th and early 20th centuries.	Sonin was well known for his studies on Bessel functions, their integral transforms, and certain uniqueness/vanishing properties. In a work on Bessel functions, he constructed a pair of functions which vanish in an interval around the origin and are reciprocal under a Hankel transform, the example which de Branges describes.
	De Branges, in constructing and analyzing Hilbert spaces of entire functions (and subspaces thereof), drew upon results and methods that traced back to Sonin’s 19th-century work. We quote from his book\footnote{de Branges, Louis,   Hilbert spaces of entire functions. Prentice-Hall, Inc., Englewood Cliffs, NJ, 1968. }, Chapter 3, section on Sonine spaces: 
	\begin{quote} {\it ``In 1880 N.  Sonine constructed a nontrivial  example of a function which belongs to $L^2(0, \infty)$, which vanishes in an interval $(0, a)$, and whose Hankel transform of order $\nu$ vanishes in the same interval. A fundamental problem is to determine all such functions."}
	\end{quote}
	De Branges and J. and V. Rovnyak, who studied these spaces in the 1960s, gave them the name “Sonine spaces”, after Sonin’s example.
	The simplest manner of constructing non-trivial functions in $L^2(\R)$ which vanish identically on the interval $I=[-\lambda,\lambda]$ together with  their Fourier transform is due to J.-P. Kahane as explained by J.-F.~Burnol in his paper\footnote{C. R. Acad. Sci. Paris, Ser. I 335 (2002) 689-692.} entitled ``Sur les `espaces de Sonine' associés par de Branges à la transformation de Fourier".

	\begin{quote} {\it ``L'argument le plus simple pour montrer concrètement l'existence de fonctions de Sonine nous a été communiqué par le Professeur Kahane: en appliquant un polynôme approprié en $x$ et $\mathrm{d} / \mathrm{d} x$ à la distribution de Poisson $\sum_{n \in \mathbb{Z}} \delta(x-n)$, on obtient une distribution tempérée nulle et de Fourier nulle dans $(-A, A)$ avec $A$ arbitraire. Après régularisation par multiplication et convolution additive par des fonctions tests appropriées on obtient une fonction (non-nulle...) dans la classe de Schwartz (donc de carré intégrable) ayant la propriété de Sonine, avec $\lambda>0$ arbitrairement grand."}\endnote{English translation: ``The simplest argument to concretely show the existence of Sonine functions 
was communicated to us by Professor Kahane: by applying a suitable polynomial 
in \(x\) and \(\mathrm{d}/\mathrm{d}x\) to the Poisson distribution 
\[
\sum_{n \in \mathbb{Z}} \delta(x-n),
\]
one obtains a tempered distribution that vanishes, together with its Fourier 
transform, on \((-A,A)\) for arbitrary \(A\). After regularization by multiplication 
and additive convolution with suitable test functions, one obtains a (non-zero) 
function in the Schwartz class (hence square-integrable) having the Sonine property, 
with \(\lambda>0\) arbitrarily large."}
	\end{quote}

\section{Prolate conditioning and the trace formula} A striking feature of \eqref{weilq} is that the right-hand side contains a  term that  defines a positive quadratic form by construction, since the trace of a positive operator is positive,
$$
\Tr\left(\vartheta(f)\mathbf S_\lambda	\vartheta(f)^*	\right) \geq 0.
$$
It is not true that the quadratic form defined by the right-hand side of \eqref{weilq} is positive, due to the additional term involving the operator
$$
P_\lambda\vee \widehat P_\lambda-P_\lambda-\widehat P_\lambda,
$$ 
which at the semiclassical level is equal to $-1$ in the small red square (for $\lambda =1$) in the following Figure:
\begin{center}
\includegraphics[scale=0.5]{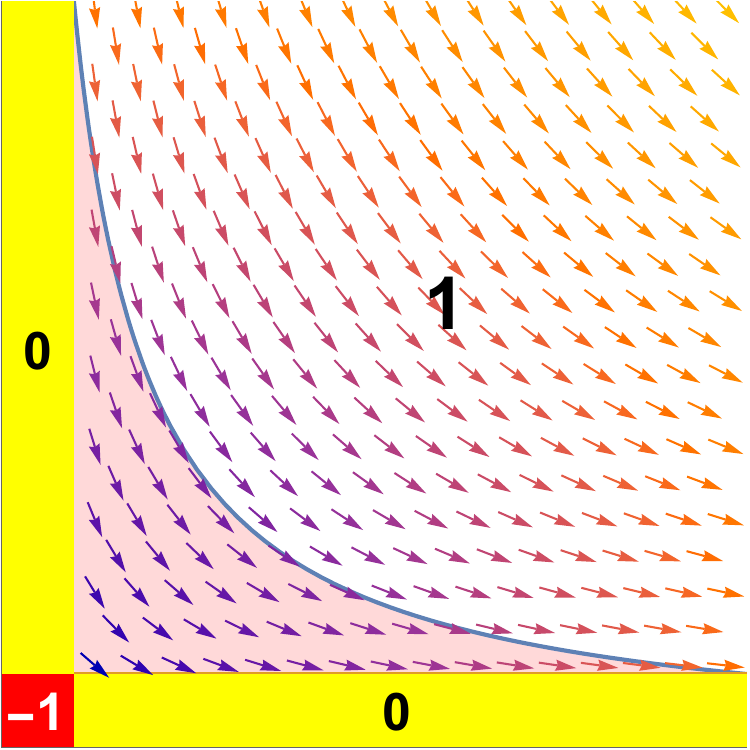}\\
\medskip
\end{center} 
Thus, the best one can hope for is to obtain conditional positivity by restricting to test functions with limited support. In fact one obtains the following result\footnote{A.~Connes and C.~Consani, 
\emph{Weil positivity and Trace formula, the archimedean place}, 
Selecta Math. (N.S.) 27 (2021), no.~4, Paper no.~77, 70 pp.}, where we denote by $\mathbf{S}$ the orthogonal projection in 
$L^2(\mathbb{R})^{\text{ev}}$ to the Sonin space $S_1$ (for $\lambda=1$).

{\bf Theorem.} {\it Let $g \in C_c^{\infty}\left(\mathbb{R}_{+}^*\right)$ have support in the interval $\left[2^{-1 / 2}, 2^{1 / 2}\right]$ and Fourier transform vanishing at $\frac{i}{2}$ and $0$. Then the following inequality holds
$$
-W_{\infty}\left(g * g^*\right) \geq \operatorname{Tr}\left(\vartheta(g) \mathbf{S} \vartheta(g)^*\right). 
$$}
A similar use of the trace formula, in its semilocal form, gives the conditional positivity of the Weil quadratic form $QW_\lambda$ in its Sonin regime, described in Section \ref{tworegimes}: under one quantitative hypothesis on the semilocal cutoff projections, which holds in the archimedean case, $QW_\lambda$ is bounded below by an explicit positive constant on the orthogonal complement of an explicit finite-dimensional space of prolate nature, built from the modes which, like the prolate functions, are close to being self-dual or anti-self-dual for the Fourier transform\footnote{See Section 8 of R.~Andrews, A.~Connes, A.~La Gatta, {\it The uncertainty operator, the Weil ground state and the zeros of zeta: a numerical study and conditional positivity of the Weil quadratic form}, arXiv:2611.13129.}.

\section{A glimpse of the shape of the archimedean place}
The non-trivial zeros of the Riemann zeta function display a striking resemblance to  the spectrum of a Dirac operator. Here are the first few non-trivial zeros of the zeta function on the critical line: 
\begin{center}
\includegraphics[scale=0.5]{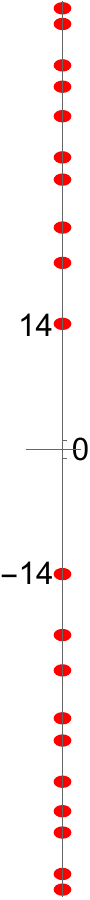}\\
\medskip
\end{center}
One can assume RH and  let $D$ be the selfadjoint  operator whose spectrum is formed of the imaginary parts of non-trivial zeros of the Riemann zeta function. One then has\footnote{A.~Connes, {\em Heat expansion and zeta}.
Ann. Funct. Anal. 15 (2024), no. 3, Paper No. 59, 13 pp.} the asymptotic expansion for $t\to 0$
	\begin{equation}\label{asymp}
	\Tr(\exp(-tD^2))\sim \frac{\log \left(\frac{1}{ t}\right) }{4 \sqrt{\pi } \sqrt{t}}-\frac{(\log 4\pi +\frac 12\gamma)}{2\sqrt{ \pi } \sqrt{t}}+2\exp(t/4)+\sum a_n t^{n/2},
\end{equation}
where $\gamma$ is Euler's constant, $a_0=-\frac 14$ and for $k>0$,  using Bernoulli  numbers $B_j$ and Euler numbers $E(k)$,
$$a_{2k-1}=
  \frac{\Gamma(k) \left(2^{2k-1}-1\right) B_{2 k}}{2\sqrt \pi(2 k)!}, \ \ a_{2k}=-\frac 14 \, \Gamma(k+\frac 12)\,\frac{E(2k)}{\sqrt \pi(2k)!}.
  $$

\begin{figure}[H]	\begin{center}
\includegraphics[scale=1]{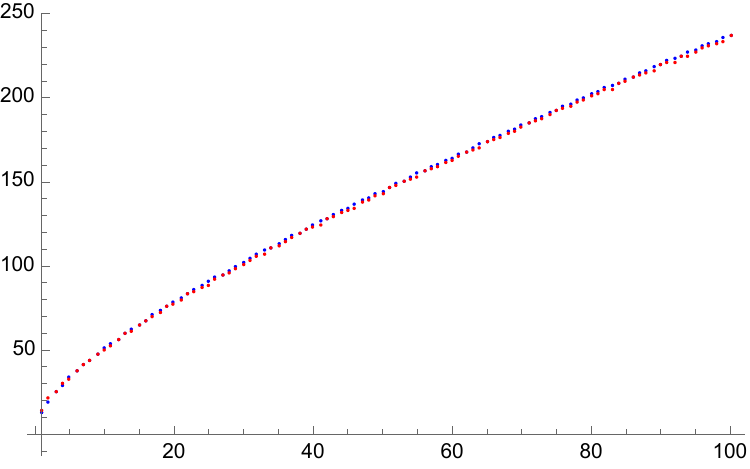}
\end{center}
\caption{The plot shows the proximity of the imaginary part of the $n$-th zero of zeta to  the $n$-th of the numbers $2\sqrt{-\nu_k}$.\label{compareplots}}
\end{figure}

In all the above applications of prolate spheroidal wave functions the miraculous existence, discovered by the Bell Labs group\footnote{This discovery can be traced back to the work of Bateman (1907).},   of a differential operator ${\bf W}_\lambda$ commuting with the angle operator plays only an auxiliary role. We now explain another ``miracle" discovered in joint work of Connes with H. Moscovici\footnote{A.~Connes, H.~Moscovici, {\em The UV prolate spectrum matches the zeros of zeta}. Proc. Natl. Acad. Sci. USA \textbf{119} (2022), no. 22.}: a careful study of the natural selfadjoint extension of ${\bf W}_\lambda$ to $L^2(\mathbb{R})$ shows that it still has discrete spectrum and that its negative eigenvalues reproduce the ultraviolet behavior of the squares of zeros of the Riemann zeta function. In a similar way the positive spectrum corresponds, in the ultraviolet regime, to the trivial zeros. This coincidence holds for two values: for $\lambda=\sqrt{2}$ with the numbers $2\sqrt{-\nu}$, where $\nu$ runs over the negative eigenvalues of one parity, even or odd, and for $\lambda=1$ with the numbers $4\sqrt{-\nu}$, where $\nu$ runs over those of both parities. The conceptual reason for this coincidence is the link between the operator
\begin{equation}
({\bf W}_{\lambda}\psi)(q) = \,- \partial (( \lambda^2- q^2) \partial )\,
\psi(q) + (2 \pi \lambda  q)^2 \, \psi(q)   \label{WLambdaq1}
\end{equation}
and the square of the scaling operator $\slashed S:=x \partial_x$. As we saw above, the compression of the scaling action $\vartheta(f)$ to Sonin's space  was shown to be the root of Weil's positivity at the archimedean place on test functions with support in the interval $\left[2^{-1 / 2}, 2^{1 / 2}\right]$, but
 	Connes had introduced in 1998 a selfadjoint extension of the prolate wave operator, 
 	and Connes and Moscovici showed that it is the only one commuting with the orthogonal projections $P_\lambda$ and $\widehat{P}_\lambda$. It is invariant under the Fourier transform and restricts to the Sonin space, unlike the scaling operator!
 	Connes and Moscovici discovered  that this restriction of ${\bf W}_{\lambda}$ to the Sonin space, which is a selfadjoint operator, provides a spectral realization of the ultraviolet regime of the zeros of the Riemann zeta function.	More precisely, on the functions of one parity, even or odd, the spectrum of this operator is formed by a  discrete sequence $\nu_k$ of negative numbers, and the numbers $2 \sqrt{\nu_k}$ for the choice $\lambda=\sqrt 2$ have the same ultraviolet behavior as the $\rho -\frac 12$, where the $\rho$'s are the zeros of zeta.\footnote{That the $\nu_k$ are all negative was proved by J.-P.~Ramis, F.~Richard-Jung, J.~Thomann, {\em New eigenfunctions for the negative part of the Connes-Moscovici prolate spectrum}. C. R. Math. \textbf{363} (2025), 1065-1081, Corollary 15.} 
 	Figure \ref{compareplots} shows the numbers $2\sqrt{-\nu_k}$, which are the positive imaginary parts of the eigenvalues of the operator $2D_\lambda$ constructed below from a Dirac square root $D_\lambda$ of ${\bf W}_\lambda$, and the imaginary parts of zeros of zeta.

 In fact,  using the Darboux process,  Connes and Moscovici constructed a Dirac square root $D_\lambda$ of ${\bf W}_\lambda$ depending on a deformation parameter, such that the imaginary eigenvalues of the operator $2D_\lambda$ are the numbers $\pm 2 \sqrt{\nu_k}$ for the choice $\lambda=\sqrt 2$ and have the same ultraviolet behavior as the zeros of the Riemann zeta function.

 This ultraviolet spectral similarity  suggests that one has spectrally captured the contribution of the archimedean place to the mysterious zeta spectrum. The operator $2D_\lambda$ and the algebra of smooth functions on $[\lambda,\infty)$, acting by multiplication, form a triple which is not a standard spectral triple, since $2D_\lambda$ is neither selfadjoint nor skew-adjoint: its spectrum has both real and imaginary parts. The metric associated to this triple is 
$$
ds^2=-\frac 14 dx^2/(x^2-\lambda^2)=\frac{1}{\alpha(x)}dx^2.
$$
One can interpret this geometry as the compactification of a two-dimensional Lorentzian surface  with periodic time, $$
ds^2=-\alpha(x)dt^2+\frac{1}{\alpha(x)}dx^2,
$$
shown in the Figures below, where the part $|x|>\lambda$ is isometrically embedded in Minkowski space and the middle piece $|x|<\lambda$ is drawn with the sign of $dt^2$ reversed.

\begin{center}
  \begin{minipage}{0.45\textwidth}
    \includegraphics[scale=0.55]{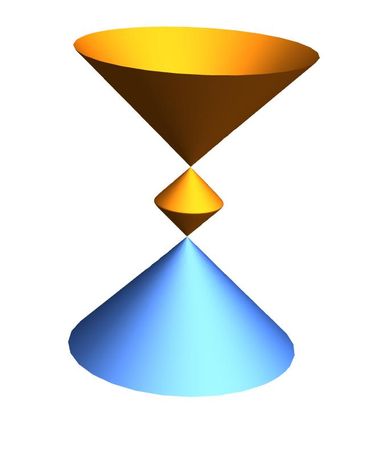}
  \end{minipage}
  \hfill
  \begin{minipage}{0.45\textwidth}
    \includegraphics[scale=0.55]{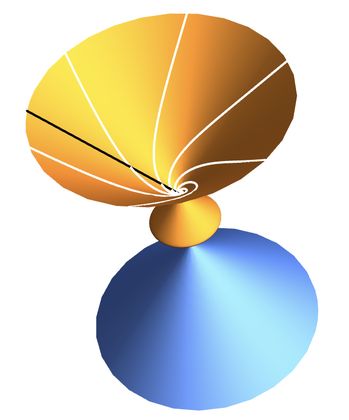}
  \end{minipage}
\end{center}
After changing coordinates to $v=t-t(x)$ with 
$$
t(x)=\frac {1}{8\lambda }  \log \left((\lambda +x)/(x-\lambda )\right)
$$
the metric becomes smooth 
$$
ds^2=4 \left(x^2-\lambda ^2\right)dv^2-2 dv dx.
$$

  The ambiguity in the choice of the Dirac square root $D_\lambda$ is deeply related to the differential Galois theory of the prolate differential equation studied by J.-P. Ramis and his collaborators\footnote{Fauvet, F.; Ramis, J.-P.; Richard-Jung, F.; Thomann, J. \emph{Stokes phenomenon for the prolate spheroidal wave equation}. Appl. Numer. Math. 60 (2010), no. 12, 1309-1319.
}.

 \newpage
\theendnotes
\setcounter{endnote}{0}

\chapter{Noncommutative spaces}

\label{NCSpaces}
\begin{quote}
{\it ``It is left to metaphysics to make this `comprehensible' or indeed to show why and in what sense it is incomprehensible. We as mathematicians have reason to be proud of the wonderful insight into the knowledge of space which we gain, but, at the same time, we must recognise with humility that our conceptual theories enable us to grasp only one aspect of the nature of space, that which, moreover, is most formal and superficial."}\\
--- Hermann Weyl\footnote{ Space-Time-Matter.}
\end{quote}

As we start this chapter, we find ourselves at a significant juncture in our journey. Throughout our book thus far, we have visited and examined many mathematical and physical concepts, weaving together threads of spectra, quanta, and geometry. Along with this, we have uncovered the profound interplay between the seemingly disparate fields of quantum mechanics, Riemannian geometry, and spectral theory.
Our journey through spectra began with the humble origins of the term spectrum, traced back to Sir Isaac Newton's groundbreaking experiments with light and prisms. From Newton's pioneering work emerged a vast landscape of inquiry, spanning the fields of physics and mathematics. We went through the origins of quantum mechanics, especially as formulated by Werner Heisenberg.
In parallel, our exploration led us to Riemannian geometry, where the curvature of space and the intricacies of manifold structure as a new notion of space were developed. From Riemann's profound insights into the nature of curved spaces, we were then led to Einstein's revolutionary theories of relativity and gravitation.

\medskip 
Now we find ourselves poised for a paradigm shift: a departure from the familiar landscapes of classical spaces and classical geometry. In Chapter \ref{SpectralShapes}, we shall encounter the concept of {\it spectral shape}, a novel framework that transcends traditional boundaries and offers a fresh perspective on the nature of spatial reality. To understand spectral shapes, however, we first need to understand better what a {\it noncommutative space} is. Drawing upon the insights gleaned from our work so far, we shall here introduce the foundations of this notion and explore its implications for our understanding of nature. 

\medskip 
The notion of a noncommutative space builds on many of the notions that we have discussed previously in the book, which come from physics and mathematics.
But the turning point in the evolution of noncommutative geometry came from the realization that rings of operators, many extremely interesting rings of operators, do have a geometric origin. 
  They arise  from a new way of dividing a space, by  taking a quotient of a space by an ergodic action, which implies that there are no interesting functions on the naive quotient space, because if such a function is measurable, then it has to be almost everywhere constant.
Thus  the traditional understanding of the space by means of the continuous functions on the space breaks down.
But fortunately, there is another way to understand the quotient, which is not to perform the quotient, but to consider directly the equivalence relation defining the quotient.
And when one considers this relation, one finds out that because of the transitivity of the relation, one obtains a noncommutative associative algebra, which more generally is associated with a {\it groupoid.}

\medskip 
Once the  natural canonical association of a ring of operators  to a foliation, as a concrete example of a groupoid,   was realized in 1976, then came  the relation between two topics, which a priori would seem to be totally unrelated.
One topic is the differential geometry of foliations, which has many interesting previous developments, such as the Godbillon-Vey invariant and all 
that.\endnote{%
The \textit{Godbillon-Vey invariant} is an invariant associated with codimension-1 foliations on differentiable manifolds. It was introduced by Claude Godbillon and Jacques Vey in 1971. The invariant arises in the cohomology of the manifold and measures the global geometric structure of a foliation.
Consider a smooth, closed, oriented 3-dimensional manifold \( M \), and let \( \mathcal{F} \) be a transversely orientable codimension-1 foliation of \( M \). This foliation can be described on all of \( M \) by a differential 1-form \( \omega \), which is nowhere zero, such that the leaves of the foliation are tangent to the kernel of \( \omega \):
\[
\omega(X) = 0 \quad \text{for all vector fields } X \text{ tangent to the leaves of the foliation}.
\]
The 1-form \( \omega \) satisfies the integrability condition (Frobenius's theorem):
\[
\omega \wedge d\omega = 0,
\]
which guarantees that \( \omega \) defines a foliation (i.e., the distribution is involutive).
This implies that  there exists a 1-form \( \eta \) such that:
\[
d\omega = \eta \wedge \omega.
\]
The \textit{Godbillon-Vey form} is then defined by the 3-form:
\[
\eta \wedge d\eta,
\]
which is closed. The \textit{Godbillon-Vey class} is the cohomology class of this 3-form in de Rham cohomology, \( GV(\mathcal{F}) = [\eta \wedge d\eta] \in H^3(M, \mathbb{R}) \).
The Godbillon-Vey invariant is the integral of this 3-form over the manifold \( M \):
\[
\text{Godbillon-Vey Invariant:} \quad \int_M \eta \wedge d\eta.
\]
If this integral is nonzero, it provides a non-trivial invariant of the foliation.

A well-known example of a codimension-1 foliation is the \textit{Reeb foliation} of the 3-dimensional sphere \( S^3 \). The Reeb foliation can be described by a 1-form \( \omega \) on \( S^3 \), which integrates to define the foliation.
For the Reeb foliation, the Godbillon-Vey invariant is \textit{zero}. On the other hand, Thurston showed that for a large class of 3-manifolds, there exist foliations whose Godbillon-Vey invariant can take any real value.}   And the other side is the fancy classification of factors, of rings of operators, which looks at first like a very introverted mathematical theory, which is only concerned with its own problems.
So once this interrelation had been established, this created the basis for the development of noncommutative geometry.
In which way?
Well, in the way that it was perceived that the ring of operators, the von Neumann algebra associated with a foliation, is only taking care of the measure theory underlying the leaf space of a foliation.
But since these mathematical entities come from differential geometry, they have a lot more structure than just their measure theory. They have a topology and differential geometry as well, like a smooth manifold, but more complicated.

\medskip 

And so it was gradually discovered that it was possible to encode this finer structure coming from differential geometry algebraically,  by refinements of rings of operators.
The first refinement, of course, is  the $C^*$-algebra, which describes the topology of the space of leaves.
But this was only a step in a long process.
The next steps coming from differential geometry led to developments which are fortunately valid in the generality of noncommutative algebras and are then illustrated and used in the context of foliations, where they can be tested and they can be applied.

\medskip

The prototypical example of a theory which emerged from this is cyclic homology, which, for instance, was then used in the context of the Godbillon-Vey invariant.
But an essential role was played by a concrete simple example: 
 the noncommutative torus.
The $C^*$-algebra of the noncommutative torus was known.
And, in fact, there had been interesting developments already by Bob Powers and Marc Rieffel on constructing idempotents in this $C^*$-algebra.
Then there was a beautiful contribution by Pimsner and Voiculescu, computing the $K$-theory of the $C^*$-algebra.
But this remained at the $C^*$-algebra level.

\medskip 

So the new input, which really was the starting point of noncommutative differential geometry, was done in 1980, in  the short paper  of Connes\footnote{A. Connes, $C^*$-algèbres et géométrie différentielle.  C. R. Acad. Sci. Paris Sér. A-B 290 (1980), no. 13, A599--A604.} 
on the differential geometry of the noncommutative torus. The smooth structure was obtained from a natural dense subalgebra $C^\infty(\mathbb{T}^2_\theta)\subset C(\mathbb{T}^2_\theta)$, and using derivations playing the role of vector fields,
one could define a Chern character and write index formulas which were entirely similar to what happens on an ordinary manifold. In fact, the great surprise was the integrality of the evaluation of the Chern character on the idempotents, sharply contrasting with the irrational value of the parameter $\theta$  labeling the noncommutative torus.
\[
\xymatrix@R=3pc@C=3pc{
K_*(A) \ar[d]_{\text{ch}} \ar@{<->}[r]^{\text{duality}} & K^*(A) \ar[d]^{\text{ch}} \\
HC_*(A) \ar@{<->}[r]_{\text{duality}} & HC^*(A)
}
\]
These results were then generalized\footnote{A.  Connes,     Non-commutative differential geometry. Inst. Hautes Études Sci. Publ. Math. No. 62 (1985), 41-144.} and the integrality of the Chern character on the idempotents was recognized as a special case of an index formula expressed as the  pairing of the Chern characters in cyclic homology and cohomology, which was developed in full generality for noncommutative algebras as shown in the above diagram.

\medskip 

Moreover, because the algebra $C^\infty(\mathbb{T}^2_\theta)$ was coming from a foliation, the Kronecker foliation, there were natural geometric constructions of finite projective modules or idempotents, elements of $K$-theory, that were associated with geometry. In fact this gave finite projective modules over $C^\infty(\mathbb{T}^2_\theta)$ associated to 
 geometric  transversals of the Kronecker foliation. In particular it showed that the usual Schwartz space $\mathcal S(\R)$ is a finite projective module over $C^\infty(\mathbb{T}^2_\theta)$. This result was later generalized by M. Rieffel.
 
 \medskip

\section{From $c$-numbers to $q$-numbers}

From the ancient teachings of the Pythagoreans to the revolutionary developments in 20th-century quantum mechanics, the statement \textit{All is Number} has maintained its relevance, albeit with a radical reinterpretation. A reinterpretation of the very notion of \textit{number}. As physicists began to investigate quantum phenomena, they found it necessary to transcend the simplicity of classical numbers and introduce the concepts of $c$-numbers and $q$-numbers, where $c$ denotes classical and $q$ represents quantum.

\medskip

In classical mechanics, $c$-numbers refer to real or complex numbers that characterize the dynamics of physical systems. These numbers align with the familiar principles of classical mechanics and serve as the foundation for classical observables. However, as quantum mechanics emerged, physicists such as Paul Dirac underscored the limitations of $c$-numbers and introduced the notion of $q$-numbers.

\medskip

Unlike their classical counterparts, $q$-numbers take the form of operators, such as matrices or their infinite-dimensional analogues, to represent observables in quantum mechanics. Instead of describing physical quantities with ordinary numbers, physicists turned to these operators, which act on the Hilbert space of states for a given system. This transition from classical to quantum mechanics thus necessitated a shift from the commutative algebra of classical observables to the noncommutative algebra of quantum mechanical observables.

\medskip

In classical mechanics, observables are typically expressed as functions defined on the phase space of a system. As a result, these classical observables can be multiplied, and this multiplication naturally follows the commutative property. However, Heisenberg's groundbreaking work in 1925, along with subsequent contributions from Dirac, Born, and Jordan, unveiled the true nature of quantum observables. They demonstrated that a quantum mechanical observable corresponds to a selfadjoint linear operator, which introduces a fundamental departure from classical mechanics.

\medskip

While these quantum mechanical operators can still be multiplied, an astonishing revelation surfaced: this multiplication is no longer commutative. Heisenberg's commutation relation, symbolized by the equation 
$$qp-pq=i \hbar,$$
stands as a quintessential example of this noncommutativity. It reveals that position and momentum operators fail to commute, thus underscoring the fundamental distinction between classical and quantum mechanics. This noncommutativity serves as the very essence of the renowned uncertainty principle put forth by Heisenberg, further highlighting the need for a more accurate description of nature.

\medskip

A decisive demonstration of the power of this transition is found in Dirac's derivation of the Einstein $A$ and $B$ coefficients for radiation. In this seminal work, Dirac replaced the complex coefficients ($c$-numbers) in the wave expansion of the electromagnetic field with $q$-numbers. This step required a fundamental conceptual shift: replacing the semiclassical constraint—where the absolute value $|a|$ of the coefficient was artificially fixed as the square root of an integer—with the operator commutation relation:
$$aa^* - a^*a = 1.$$
Once this algebraic rule was imposed, the discrete nature of the field (photons) emerged naturally from the mathematics, rather than being imposed as an external condition.

\medskip

Consequently, to encapsulate the intricacies of quantum phenomena, the classical $c$-numbers had to give way to their quantum counterparts, the $q$-numbers. By replacing the commutative algebra of functions on a space with the noncommutative algebra of operators on a Hilbert space, physicists were able to account for the peculiar behavior exhibited by quantum systems. This substitution of $c$-numbers with $q$-numbers emerged as a necessary step toward a more comprehensive understanding of the quantum world.

\medskip

In what follows, we will explore the profound implications of noncommutative algebra not only in quantum mechanics but also in the field of geometry, uncovering new connections between abstract mathematical structures and the physical world.

\medskip

There is a compelling instance where one can clearly visualize the role that noncommutative algebra plays in encoding geometric spaces. 
This can be understood through a linguistic analogy: when one utilizes noncommutative algebras, the ``words" formed by the elements of the algebra do not collapse. In this way, they retain a vast amount of information compared to their counterparts in the commutative world.
This tells us that the coordinate algebra, when noncommutative, contains information expressed much more compactly and simply than if it were forced into a commutative framework, exactly as the information content of a book would collapse if one were to reduce it merely to its set of constituent letters, ignoring their order.

\medskip 

The primary example of this—which lies at the conceptual root of the Standard Model—is the following. 
Suppose one wishes to express functions on the 2-sphere. One could certainly achieve this using commutative coordinates and a constraining equation. 
 However, it turns out that it is not the algebra of scalar functions on the 2-sphere, but rather the algebra of $2 \times 2$ matrix-valued functions on the 2-sphere that is much simpler to explain. This is because it arises simply as the free product of the algebra of $2 \times 2$ matrices and a punctuation symbol.

\medskip 

More precisely, the algebra $\cA=M_2(\mathbb{C}) \star Y$ is obtained by adjoining to the matrix algebra $M_2(\mathbb{C})$ a symbol $Y$, acting as a punctuation mark, such that $Y$ does not commute with the elements of $M_2(\mathbb{C})$. This symbol is required to satisfy three simple rules: it is selfadjoint ($Y^*=Y$), it squares to unity ($Y^2=1$), and its trace vanishes ($\langle Y \rangle = 0$). Here, the trace is taken with respect to $M_2(\mathbb{C})$; \ie it is the sum of the diagonal elements of $Y$ when represented as a matrix of elements of the reduced algebra $\cB=e_{11}\cA e_{11}$. Using the matrix units $e_{ij}\in M_2(\mathbb{C})$ to identify $\cA$ with $M_2(\cB)$, the components $y_{ij}$ of $Y$ all belong to the corner algebra $e_{11}\cA e_{11}$ and are given explicitly as follows:
$$
Y = \begin{pmatrix}
y_{11} &y_{12}  \\
y_{21}  & y_{22} 
\end{pmatrix}, 
$$
where
$$ 
y_{11} :=e_{11} Ye_{11} , \quad  y_{12} :=e_{11} Ye_{21}, \quad   y_{21} :=e_{12} Ye_{11}, \quad  y_{22} :=e_{12} Ye_{21}.
$$ 
One then endows the involutive algebra $\cA=M_2(\mathbb{C}) \star Y$, generated by $M_2(\mathbb{C})$ and $Y$, with the norm obtained by taking the supremum over all unitary representations. This norm is finite, leading to the following result:

\medskip 

\noindent {\bf Fact.} {\it The involutive algebra completion of $\cA=M_2(\mathbb{C}) \star Y$ for the norm
$\|x\| := \sup_\pi \|\pi(x)\|$
is canonically isomorphic to the  involutive algebra 
$C\left(S^2, M_2(\mathbb{C})\right)$ of continuous matrix-valued functions on the 2-sphere.}

\medskip 

The derivation is straightforward. The conditions $Y = Y^*$ and $\langle Y \rangle = 0$ imply that $y_{11} = t$ with $t = t^*$, $y_{22} = -t$, and $y_{21} = y_{12}^*$. Hence, the matrix representation of $Y$ takes the form:
$$
Y = \begin{pmatrix}
t & z \\
z^* & -t
\end{pmatrix}.
$$
The relation $Y^2 = 1$ yields the system:
$$t^2 + z z^* = 1, \quad t z = z t, \quad z^* t = t z^*, \quad z^* z + t^2 = 1.$$ 
Consequently, $z$ is normal and commutes with $t$. Thus, the subalgebra $\mathcal{B}$ generated by the coefficients $y_{ij}$ is commutative, and its copy $b\mapsto\sum_i e_{i1}be_{1i}$ (the scalar matrices of $M_2(\mathcal{B})$) is the center of $\mathcal{A}=M_2(\mathcal{B})$. Every point of the sphere
$$S^2 = \{ (t, z) \in \mathbb{R} \times \mathbb{C} \mid z \bar{z} + t^2 = 1 \}$$
gives rise to an irreducible representation, and conversely every irreducible representation arises in this way, so that the completion of $M_2(\mathbb{C}) \star Y$ is $C\left(S^2, M_2(\mathbb{C})\right)$.

\medskip

The mathematical content, and perhaps even the metaphysical implication, of this example is clear. The case of the 2-sphere suggests that the most efficient manner to encode geometric objects at the algebraic level is by admitting a finite degree of noncommutativity among the coordinates. By allowing  this internal structure, one can encode the rings of functions on manifolds in a  remarkably economical manner. As we shall see later, this algebraic parsimony provides a compelling explanation for the presence of non-abelian gauge theories: it suggests that the gauge fields governing the forces of nature are essentially the inevitable consequence of describing spacetime geometry through slightly noncommutative coordinates.

\section{What is a noncommutative space  anyhow?}

\begin{quote}
{\it ``The notion of `space' is undoubtedly one of the oldest in mathematics. It is so fundamental in our geometric understanding of the world that it remained more or less implicit for over two millennia. Only in the past century has this notion gradually freed itself from the tyrannical grip of immediate perception (of a single `space' surrounding us) and its traditional theorization (Euclidean), to acquire its own autonomy and dynamics. Nowadays, it is among the few notions most universally and commonly used in mathematics, familiar to every mathematician without exception. Moreover, it is a protean notion, with a myriad of faces, depending on the type of structures incorporated into these spaces. From the richest of all (such as the venerable `Euclidean' structures, or the `affine'  and `projective' structures, or even the `algebraic' structures of the `varieties' of the same name, which generalize and flexibilize them) to the most stripped-down: those where every element of quantitative information seems to have disappeared irretrievably, leaving only the qualitative quintessence of the notion of `proximity'  or `limit,' and the most elusive version of the intuition of form (called `topological')."}\\
---Alexandre  Grothendieck, \textit{R\'ecoltes et Semailles}.
 
\end{quote}
\medskip

What distinguishes the modern conception of space,  manifest both in Grothendieck's topos theory and in noncommutative geometry, from its classical predecessors is a fundamental shift in the role of the point. A classical space is, at its core, a set of inert points, upon which a topology or smoothness is imposed as an external structure. The points themselves are static and isolated until  ``glued" together by these external rules.

\medskip 

The radically new feature shared by the spaces described by a topos and those of noncommutative geometry is the introduction of \textit{interaction} between the points. They are no longer isolated monads but dynamic participants in a structure defined by their relations.

\medskip

In the context of a topos, this interaction is structural: the  ``points" are objects within a category, and their very identity is determined by the web of morphisms (arrows) connecting them. The geometry does not reside in the elements, but in the interactions encoded by the category.

\medskip

Similarly, in the realm of noncommutative spaces, this interaction arises from the algebra itself. The defining
 feature, namely noncommutativity, creates a non-trivial relation between $A B$ and $B A$. This implies that the coordinates of the space are no longer passive labels but operators that interfere with one another. This algebraic ``tension" replaces the static set-theoretic definitions of the past.

\medskip 

Before we get  into the concept of \textit{spectral shapes}, which will reveal a remarkable compatibility with quantum mechanics and Riemann's intuition on the forces of nature, we must first step back. We must explore this basic notion of a \textit{noncommutative space}, where the geometry is born not from the proximity of static points, but from the dynamics of their interaction.

\subsection{From local sheaves to global algebras}

The profound relationship between algebra and geometry,  formalized through the duality between geometric spaces and the spectra of their coordinate algebras, is one of the cornerstone ideas of modern mathematics. In the classical framework, this duality runs deep: by studying the commutative algebra of functions on a space, one can reconstruct the space itself. This is the essence of the Gelfand-Naimark theorem for compact spaces and the foundation of Grothendieck's approach to algebraic geometry.

\medskip

However, in the commutative world, this duality faces a crucial limitation when describing complicated geometries. A single commutative ring often suffices only to describe ``affine" shapes, namely simple, local patches of geometry. To describe a global, non-trivial geometric object (like a complex manifold or a scheme), classical algebraic geometry is forced to glue these local patches together. This necessitates the introduction of a \textit{sheaf} of commutative algebras: a sophisticated machine that tracks how local algebraic data is stitched together to form a global whole.

\medskip

The revolutionary step taken by noncommutative geometry is to bypass this ``gluing" process entirely. We replace the sheaf of local commutative algebras with a single, global noncommutative algebra. 
The introduction of noncommutativity allows the algebra to encode global topology, singularities, and even the disconnected nature of the space within its own internal structure, without the need to subdivide the space into local charts. In this framework, the complexity that was previously handled by the sheaf cohomology of the space is now absorbed into the rich algebraic structure of the noncommutative coordinate ring.

\medskip

Thus, the duality evolves. It is no longer merely a translation between static shapes and commutative rings. It becomes a correspondence where the global properties of a noncommutative algebra generate a geometry that does not require points to be glued together, but rather allows them to emerge from a unified algebraic entity.

\subsection{The Gelfand-Naimark theorem}

To a large extent,   the history of mathematics can be seen as the history of finding new  ways of
formulating this   algebra-geometry duality.  
To give some examples,   let us  mention the work of 
Descartes on  analytic geometry, Hilbert on affine varieties and commutative
algebras, and Gelfand and Naimark on  compact spaces and commutative unital 
 $C^*$-algebras. Let us elaborate on the last since the concept of spectrum of an algebra appears in the purest manner
 and is directly related to the notion of spectrum of operators. 
 
\medskip

The foundational apparatus of noncommutative geometry originates in the theory of operator algebras. A grasp of these structures is the prerequisite for appreciating the full scope of the general theory, as they provide the tools to describe spaces that are far-reaching generalizations of classical point sets. 

\medskip 

Within this framework, there is a precise division of labor: while the measure-theoretic properties of such spaces are encoded by von Neumann algebras, the topology is captured by a distinct class of operator algebras known as $C^*$-algebras. The name itself is somewhat opaque and uninviting;\footnote{A more historically and conceptually appropriate name would be \textit{Gelfand algebras}, honoring the duality principle central to their role.} yet, to understand the geometry of the quantum world, it is essential to uncover the origin and the immense power concealed behind this technical label.

\medskip 

To demystify the somewhat awkward appellation ``$C^*$-algebra,''  one can trace the letter $C$ to the fundamental role of   complex numbers, and the superscript $*$ to the crucial role of the involution (the adjoint operation). In fact the historical origin of the letter $C$ in the name ``$C^*$-algebra" was explained to us by J. Dixmier. It was introduced to refer to norm-closed involutive algebras of operators in Hilbert space and these were considered 
 {\it  concrete},  whence the letter $C$ to stress this point!

 \begin{figure}[H]
\begin{center}
\includegraphics[height=260bp]{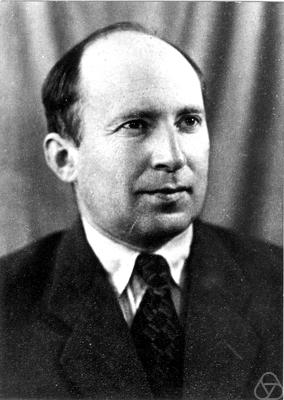}
\end{center}
\caption{Israel  Moiseevich Gelfand (1913-2009),  the founder of the theory of Banach algebras.  Together with Mark  Naimark,  he laid down the foundations of the theory of 
$C^*$-algebras, also known as noncommutative topology. Photo (1955): Konrad Jacobs, Oberwolfach Photo Collection, CC BY-SA 2.0 de.}
\end{figure}

\medskip

\medskip 

Indeed, concretely, a $C^*$-algebra is an algebra of operators on a Hilbert space that is closed in the norm topology and stable under the operation $T \mapsto T^*$. However, the true power of $C^*$-algebras lies in their abstract characterization: they can be defined intrinsically as Banach algebras equipped with an involution satisfying the $C^*$-identity $\|x^*x\| = \|x\|^2$. Remarkably, one does not even need to postulate an external norm structure; the norm is uniquely determined by the algebraic structure of the involution via the spectral radius formula:\footnote{Specifically, $\|a\|^2 = \lim_{n \to \infty} \|(a^*a)^n\|^{1/n}$, and by Gelfand's formula this limit is the spectral radius of $a^*a$, $\sup\{|\lambda| : a^*a-\lambda \text{ not invertible}\}$, which depends only on the algebra. }
$$ \|a\|^2 = \text{Spectral Radius}(a^*a).  $$
This implies that the topology of the algebra is rigidly fixed by its structure   as an involutive unital algebra.\footnote{Note that the field of complex numbers acquires a canonical topology only when endowed with the involution given by complex conjugation;   otherwise as an abstract field it admits an enormous group of discontinuous automorphisms as we explained in the discussion of Galois ambiguity.}
The link between this abstract definition and the concrete world of operators on a Hilbert space is forged by the Hahn-Banach theorem, which guarantees the existence of  positive functionals (states) to construct the Gelfand-Naimark-Segal (GNS) representation.

\medskip 

There are many natural examples of commutative $C^*$-algebras that do not arise as functions on a geometric space initially. For instance, the convolution algebra of a locally compact abelian group is a $C^*$-algebra.\footnote{Strictly speaking, the $C^*$-completion of the convolution algebra $L^1(G)$.} In this context, the Gelfand representation recovers the Pontryagin dual of the group as the spectrum of the convolution algebra, and the resulting isomorphism is precisely the Fourier transform.

\medskip 

In the simplest commutative case, that of the unital $C^*$-algebra $C^*(T)$ generated by a single selfadjoint operator $T=T^*$, the associated compact space is the spectrum $\text{Spec}(T) \subset \mathbb{R}$ of the operator. 
Generally, the ``points'' of the compact space associated with a commutative unital $C^*$-algebra $A$ are the characters of $A$, \textit{i.e.}, the non-zero $*$-homomorphisms $\chi: A \to \mathbb{C}$. Such characters are automatically of norm 1, satisfying $|\chi(a)| \leq \|a\|$ for all $a \in A$. 

\medskip 

The celebrated Gelfand-Mazur theorem on the non-existence of normed fields over $\C$, except for the field $\C$ of complex numbers, implies that the spectrum (the space of characters) is always non-empty. This pivotal theorem should be viewed as a far-reaching generalization of the fundamental theorem of algebra (the existence of roots for polynomials over $\mathbb{C}$).

\medskip

Returning to the algebra $C^*(T)$ generated by a single selfadjoint operator $T=T^*$, one obtains a dense subalgebra by considering polynomials $p(T)$ with complex coefficients. If $\lambda$ is an eigenvalue of $T$, that is, if there exists a unit vector $\xi$ such that $T\xi = \lambda\xi$, then $\lambda \in \mathbb{R}$, and the evaluation map $\chi(p(T)) := p(\lambda)$ extends continuously to a character of $C^*(T)$ defined by $\chi(a) = \langle a\xi, \xi \rangle$. 
Crucially, this logic extends beyond eigenvalues. It applies whenever there exists a sequence of unit vectors $\xi_n$ such that $\|T\xi_n - \lambda\xi_n\| \to 0$. This condition of being an ``approximate eigenvalue'' holds if and only if the operator $T - \lambda$ fails to be invertible in $C^*(T)$. This provides the precise algebraic characterization of the spectrum: a set defined not by geometry, but by algebraic invertibility.

    \medskip

The fundamental insight of operator algebras is that all information about a compact Hausdorff space is fully encoded in the involutive algebra of continuous complex-valued functions on that space. This crucial property of the complex numbers (and the real numbers) is notably absent in other local fields, such as the $p$-adic fields, due to the totally disconnected nature of their topology.

\medskip

This distinction is perhaps best illuminated by Urysohn's lemma, a cornerstone result in topology. It guarantees that for any two disjoint closed subsets of a normal topological space, there exists a continuous real-valued function that separates them (taking the value 0 on one set and 1 on the other). When the target field is $\mathbb{R}$ or $\mathbb{C}$, the connectedness of the field allows for the existence of such non-trivial continuous paths between values.

\medskip 

Consider, for example, the circle $S^1$ as our space, and take the north and south poles as two disjoint closed subsets. If we attempted to construct a continuous function from the circle to the field of $p$-adic numbers $\mathbb{Q}_p$, mapping the south pole to 0 and the north pole to 1, we would face an immediate contradiction. Any path connecting the two poles on the circle is a connected set. Since the continuous image of a connected set must be connected, and the $p$-adic numbers form a totally disconnected space, the image of the path must collapse to a single point. Thus, any continuous function from a connected space to $\mathbb{Q}_p$ is necessarily constant.

\medskip 

The real numbers, and by extension the complex numbers, therefore enjoy a unique status as the perfect target for continuous functions. It is this specific topological feature, the ability to support continuous variation, that underpins the duality between geometry and algebra. This intrinsic necessity of using $\mathbb{C}$ lies at the very root of noncommutative geometry: $\mathbb{R}$ is just as connected, but it is over $\mathbb{C}$ that the Gelfand-Mazur theorem on normed fields guarantees that the spectrum is non-empty.

\medskip

This unique topological capacity of the complex numbers culminates in the celebrated Gelfand-Naimark theorem. This theorem does not merely suggest a similarity between algebra and geometry; it establishes a rigid, mathematically precise dictionary translating every concept from one language to the other.

To state this duality formally, let us introduce the two specific categories involved:
\begin{itemize}
    \item \emph{Compact spaces:} The category $\mathcal{K}$ whose objects are compact Hausdorff topological spaces $X$, and whose morphisms are continuous maps $\varphi: X \to Y$.
    \item \emph{Commutative algebras:} The category $\mathcal{A}$ whose objects are commutative unital $C^*$-algebras $A$, and whose morphisms are unital $*$-homomorphisms $\phi: A \to B$.
\end{itemize}

The bridge between these worlds is built via the assignment $X \longmapsto C(X)$, where $C(X)$ is the algebra of continuous complex-valued functions on $X$. Crucially, this correspondence inherently reverses the direction of relationships, a property known as contravariance. A continuous map $\varphi: X \to Y$ between spaces induces a homomorphism $\varphi^*: C(Y) \to C(X)$ between algebras, defined by the ``pullback'' composition:
$$ \varphi^*(f) = f \circ \varphi, \quad \text{for all } f \in C(Y). $$

We can now state the theorem that serves as the foundation for the entire generalization to noncommutative geometry:

\begin{theorem*}[Gelfand-Naimark\endnotemark]\endnotetext{It is not difficult to see that given the algebra of continuous functions on a compact space, one can recover the space from the characters of the algebra of functions.
But what is much more difficult and interesting is to characterize the algebras which are obtained in this process.

\medskip

To this end, it is best to use complex numbers rather than real numbers and to keep track of the complex conjugation as providing on this algebra of functions an involution which replaces a function  by the complex conjugate function.
The reason why one can characterize the algebras obtained in this way is a fundamental result which is valid for algebras called Banach algebras.
For these algebras, an additional structure is given by a norm.
This norm endows the corresponding linear space with the  structure of a Banach space, that is, of a complete normed space.
Now the essential result which is at the core of the characterization of the corresponding algebras is the following.
It says that when you consider Banach algebras, namely algebras which are Banach spaces  but for which the norm is compatible with the product in the sense that the norm of a product is less than or equal to the product of the norms, then if the algebra happens to be a field, then it is necessarily one-dimensional and is equal to the complex numbers.

\medskip

So this key result, which is due to Gelfand and Mazur, is at the core of the theory and is based on complex analysis, but it can be  stated more generally and in doing so, one obtains the relation between the notion of spectrum as we previously saw from spectra of operators related to physics and eventually the notion of spectrum of an algebra.
So the general formulation is that if you take an element in a Banach algebra, the spectrum of this element is non-empty.
This notion of spectrum of an element is purely algebraic since for a complex number, to be in the spectrum of an element  just means that the difference between the element and the scalar is not invertible.

\medskip

This type of result is very close to the fact that the complex numbers are algebraically closed and relies really on the fact that a complex analytic function on the whole plane which goes to zero at infinity is necessarily equal to zero.
With this result, one obtains that maximal ideals in a commutative unital Banach algebra are of codimension one and hence correspond to characters of the algebra, i.e.,  to morphisms from the algebra to the algebra of complex numbers.
Thus, this result is providing a magnificent tool to construct very non-trivial algebraic functions which are characters of the algebra since the description in terms of  maximal ideals  is easy to use in the sense that they are easy to obtain using a maximality argument whereas characters are much more difficult to construct.

\medskip

But we are only halfway through in the sense that one has to understand in which way the norm on the algebra of continuous functions on a compact space is in fact a by-product of the algebraic structure.
This holds in general for what are called $C^*$-algebras and one can say that this name, this terminology of $C^*$-algebras, is rather poor since it serves as a mnemonic device to remind one that one is working over the complex numbers, this is for the $C$, and one is working with an involution, that's for the star. 
But it doesn't in any way qualify  the transcendental power which is obtained from this notion in a constructive manner and resembles unfortunately the poor naming of notions by the initials of the discoverers.

\medskip

Now the key property which gives to the norm a purely algebraic definition is the following.
The first fact is that if one wants to know the norm of an element in a $C^*$-algebra one just considers the product of this element by the adjoint, the adjoint being  what you get when you apply the involution to the element, and that moreover for this product of the element by the adjoint, its norm is simply the radius of its spectrum.
So what one obtains is that for a $C^*$-algebra, for such an algebra, the norm is not an additional structure which one has to impose on the algebra, but it is a structure which is a by-product of the purely algebraic data which is that of an involutive algebra.

\medskip

So using this fact, and  the result of Gelfand and Naimark, one can answer the criticism that would normally come to mind if one had given, on the algebraic side, as a characterization of which algebras are obtained, the following answer, which is often given, which is that on the side of the algebra you would have a normed algebra fulfilling certain rules.
The reason why this would not be satisfactory in any way is that somehow this answer on the algebraic side would mix algebra with topology and would hence no longer be pure, whereas with this characterization of the norm from the involutive algebra, what one has on the algebraic side is purely algebraic.}
The functor $X \longmapsto C(X)$ establishes a contravariant equivalence of categories between the category of compact Hausdorff spaces and the category of commutative unital $C^*$-algebras. 

\medskip 

The inverse functor assigns to a commutative unital $C^*$-algebra $A$ its spectrum, $\Spec(A)$, defined as the space of characters (non-zero $*$-homomorphisms $\chi: A \to \C$) equipped with the Gelfand topology.
\end{theorem*}

This theorem establishes that any natural construction involving compact spaces and continuous maps possesses a purely algebraic reformulation. Conversely, any statement regarding commutative $C^*$-algebras\index{C*-algebra} and their morphisms translates directly into a purely topological fact.

\medskip 

Crucially, however, the defining axioms of a $C^*$-algebra do not require commutativity. The algebraic machinery functions perfectly well without it. The duality that exists in the commutative case, guaranteed by the Gelfand-Naimark theorem, suggests the existence of a vast, unexplored territory. By dropping the assumption of commutativity on the algebraic side, one effectively unlocks the geometric counterpart of these general, noncommutative algebras.

\medskip 

We are thus led to define the category of \textit{noncommutative compact spaces} explicitly as the dual of the category of arbitrary (not necessarily commutative) unital $C^*$-algebras. 
This is not merely a linguistic convenience. The viability of this proposal rests on two solid pillars: first, the existence of a rich supply of concrete examples (such as the irrational rotation algebras or quantum groups); and second, the remarkable capability to extend classical topological and geometric tools to this new class of ``spaces.''

%Around 1980  it was discovered\footnote{Alain Connes, {\it $C^*$-alg\`{e}bres et. G\'{e}om\'{e}trie Diff\'{e}rentielle,} CR Academie Science, Paris.}   that a  natural framework to tackle certain problems of topology like the Novikov conjecture  would be through geometry and topology of noncommutative spaces. This is quite surprising, but in fact we should not forget that often in mathematics, the  most natural approach to certain difficult problems is to build a meta theory that includes  the original one as a special case. For example, natural proofs of many statements say in number theory about natural numbers start  by invoking facts about rational, real, complex or p-adic numbers first.  

\medskip

The inadequacy of the classical set-theoretic notion of space is most glaring when one encounters highly singular spaces arising from quotient constructions. In classical geometry, identifying points via an equivalence relation, as in the orbit space of a group action or the leaf space of a foliation, often leads to pathological results.

\medskip

When the action is ergodic or the foliation generic, the resulting quotient space is topologically ``trivial'': the points become inextricably mixed, typically yielding a non-Hausdorff space where effective separation is impossible. In these scenarios, the classical quotient operation is destructive; it forces identifications that collapse the topological structure, resulting in a loss of vital information.

\medskip

Noncommutative geometry offers a radical shift in perspective. Instead of forcing the identification of points $x \sim y$ geometrically (which destroys the space), we encode the equivalence relation algebraically. This is achieved through a process known as \textit{noncommutative quotienting}. 

\medskip

The key insight is to construct an algebra that contains not only the functions on the original space but also the operators representing the transitions between identified points. The resulting structure, typically the crossed product by a group action or, more generally, the convolution algebra of a groupoid, retains the full dynamical information of the equivalence relation. 
Rather than a static, pathological space, we obtain a rich, non-trivial noncommutative algebra that effectively ``remembers'' the entire web of identifications. This construction converts the intractable geometry of the quotient into a well-behaved algebraic structure, the details of which we shall explore in the next section.

\section{How  to  divide a space?}

\begin{quotation}
\noindent {\it ``...so few and far between are the occasions for forming notions whose specialisations make up a continuous manifoldness, that the only simple notions whose specialisations form a multiply extended manifoldness are the positions of perceived objects and colours. More frequent occasions for the creation and development of these notions occur first in the higher mathematic."} \\
---  Riemann, Habilitation Lecture.
\end{quotation}

As we discussed earlier, Riemann noted in his Habilitation Lecture that the construction of new manifolds is a challenging problem and requires advanced mathematics.
Most probably, he had algebraic geometry in mind as a natural source for producing smooth manifolds. However, he himself had inaugurated the process of cutting and patching when constructing Riemann surfaces in the context of analytic continuation.
Subsequent to Riemann, mathematicians realized that they could generate numerous new spaces by partitioning an existing space into pieces and taking these pieces as the points of a new space.
All you need is an equivalence relation on the set of points of your initial space.
This process is known as {\it dividing} or {\it quotienting} a space by an {\it equivalence relation}.
It is a remarkable fact that many of the spaces of interest in mathematics are obtained this way.
This includes {\it homogeneous spaces}, defined as the quotient of a group by a subgroup.
Under favorable conditions, this method produces well-behaved new spaces.
To illustrate, consider the simple example of forming a circle from an interval by identifying its endpoints, or creating a torus by identifying the opposite edges of a rectangle.

  \begin{figure}[H]
\begin{center}
\includegraphics[scale=0.4]{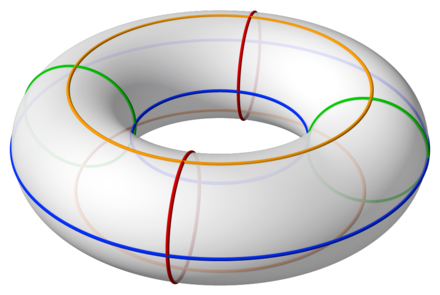}
\end{center}
\caption{A torus is  a quotient of a rectangle.}
\end{figure}

\begin{figure}[H]
\begin{center}
\includegraphics[scale=0.3]{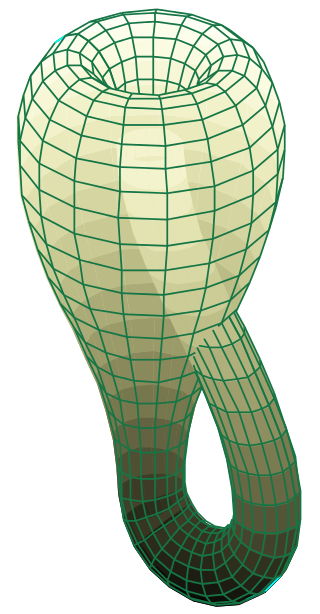}
\end{center}
\caption{A Klein bottle is  a quotient of a rectangle. (By Tttrung, Wikipedia.) \label{KleinB} }
\end{figure}

Similarly, we can construct spaces of a more complex nature, such as the Klein bottle or the projective plane.
It is worth mentioning that these latter two spaces cannot be embedded in three-dimensional Euclidean space and hence lie beyond our sensory experience.
Another common instance of such constructions is the class of {\it moduli spaces}, where one tries to classify some objects, say all Riemann surfaces of a given genus, up to isomorphism, and provide a way to parametrize these objects into a universal family.
Another instance of this is the space of lines on a compact flat torus.
And even though the idea of a line is fairly straightforward, the space of such lines turns out to be a very non-trivial space, which is, in fact, a prototype of a noncommutative space.

\medskip

Let us illustrate this phenomenon concretely by considering the space of \emph{all} lines on a flat, compact 2-torus $\mathbb{T}^2 = \R^2/\Z^2$. 
A line on the torus is defined as the image of a straight line in the universal cover $\R^2$. Two lines in the plane define the same line on the torus if and only if they differ by an element of the lattice $\Z^2$. 
If we invoke the axiom of choice, the set of such distinct lines on the torus has the cardinality of the continuum, $|\R|$. Set-theoretically, there is an abundance of distinct lines.
Nevertheless, this space admits no effective classification by classical real-valued invariants. While its raw set-theoretic cardinality is that of the continuum, the \emph{effective cardinality} of this space (its Borel cardinality, in descriptive set theory) is strictly larger than the continuum, in the sense that no Borel function to $\R$ tells the lines apart; it is essentially unclassifiable.

\medskip

This intractability is a direct consequence of the ergodic nature of the equivalence relation, which manifests locally within specific families of lines.
Consider the subset of lines on the torus that have a fixed, irrational slope $\theta$. This subset is isomorphic to the quotient of the circle $S^1$ (viewed as a transversal section) by the rotation of angle $\theta$. 

\medskip

Because $\theta$ is irrational, this rotation maps the circle onto itself in an ergodic manner with respect to the invariant Lebesgue measure. A fundamental result of ergodic theory dictates that any measurable function from this quotient space to $\R$ must be constant almost everywhere. 

\medskip

Since the space of \emph{all} lines contains these ergodic subsets for every irrational slope, any attempt to define a measurable invariant for the global space faces the same obstruction. A measurable map $f: \{\text{Lines on } \mathbb{T}^2\} \to \R$ typically cannot separate distinct lines; on each irrational slope, it collapses to a constant almost everywhere. Thus, the moduli space of lines on $\mathbb{T}^2$ lies beyond the scope of separation by classical variables.

%\begin{figure}[H]
%\begin{center}
%\includegraphics[scale=0.6]{Knotted.png}
%\end{center}
%\caption{Any compact Riemann  surface  of genus $g\geq 2$ is the quotient of the Poincar\'e  upper half plane by a Fuchsian group. It can also be realized as the identification space of a hyperbolic $4g$-gon. }
%\end{figure}

\medskip

It turns out that a vast array of these intractable quotient spaces,  including the space of lines (geodesics) on a compact Riemann surface of genus at least one, can be unified under a single geometric framework: they are effectively instances of the space of leaves of a foliation. While this identification is not always immediately transparent, it implies that the seemingly chaotic nature of these diverse quotients is structurally identical to the transverse behavior of a foliated manifold.

\medskip

Consequently, it is of paramount importance to recognize that the leaf space of a foliation on a compact smooth manifold is not merely a pathological topological set. Rather, it naturally and canonically generates a specific \textit{ring of operators} (or von Neumann algebra). 

\medskip

Through this correspondence, we uncover a remarkable duality: constructions that are extremely natural from the geometric standpoint provide access to the deepest and most complex sectors of the theory of von Neumann algebras. The geometric intuition of foliations thus becomes a powerful probe into the abstract world of operator analysis.

\medskip

  Let us therefore outline, in its simplest conceptual form, the construction of the ring of operators canonically associated to a foliation. Without getting  into immediate technicalities, we wish to convey the core intuition.
As we have seen, the ergodic nature of the foliation precludes any non-trivial assignment of a complex number to each leaf; any such measurable invariant is forced to be constant almost everywhere. 
However, inspired by the formalism of quantum mechanics and the insights of Dirac, we can overcome this barrier by replacing classical values ($c$-numbers) with operators ($q$-numbers).

\medskip

Geometrically, each leaf $L$ of the foliation is, in its own right, a smooth manifold—typically a non-compact one. A natural first impulse might be to associate to this manifold the Hilbert space of square-integrable functions, $L^2(L)$. 
However, this turns out to be a fundamentally flawed choice. To define the space of square-integrable functions, one must select a specific measure (analogous to the Lebesgue measure) on the manifold. For a general non-compact smooth manifold, there is no canonical choice of such a measure. Any choice would be arbitrary, breaking the natural symmetry we seek to preserve.

\medskip

There is, however, a canonical resolution to this impasse. Instead of considering functions on the non-compact manifold (the leaf), we turn our attention to geometric objects known as \textit{half-densities}.
The decisive virtue of a half-density $\xi$ is that its modulus squared, $|\xi|^2$, is an ordinary 1-density. A density is an intrinsic object that can be integrated over the manifold without requiring the choice of an auxiliary measure or volume form.

\medskip

While the non-compact nature of the leaf implies that not all smooth half-densities are square-integrable, those that are form a space whose completion is the Hilbert space $H_L$ of square-integrable half-densities on the leaf.  This Hilbert space is canonically associated to the leaf $L$; it depends on no external choices.

\medskip

We are now in a position to execute the conceptual shift (inspired by Dirac) from classical variables to quantum variables. Instead of searching for a function that assigns a scalar value ($c$-number) to each leaf, which we know ergodicity forbids,  we assign to each leaf a $q$-number: an operator acting on the canonical Hilbert space $H_L$.

\medskip

The elements of the ring of operators associated with the foliation are thus families of operators, often termed \textit{random operators} in this context. Formally, for each leaf $L$, one defines a bounded operator $T_L$ acting on $H_L$, with norms $\|T_L\|$ bounded independently of $L$. 
A prototypical example of such a random operator is the multiplication operator defined by restricting a global function on the ambient manifold to the individual leaf. 
While a rigorous definition requires that these families satisfy specific measurability conditions across the leaves, we shall omit these technical details to focus on the structure itself.

\medskip

And thus there is a way to obtain very abstractly from the foliation,  without making any choice, a von Neumann algebra. 
In the simplest case,  where the foliation would just consist of points, we  would simply obtain  the algebra $L^\infty(V)$  of bounded measurable functions on the manifold, modulo equality almost everywhere for the smooth measure class. 
So in general  the algebra of measurable bounded functions,  up to vanishing almost everywhere,   is replaced  by the noncommutative algebra of random operators. 
And the algebraic operations are the obvious ones.
You can add two random operators, you still obtain one, and you can multiply leafwise the random operators and you still obtain one.
Now what is quite remarkable is that this algebra of bounded random operators turns out to be a ring of operators, in the sense of von Neumann, even though you don't have any natural Hilbert space in which these operators will act.

\medskip 

So  this process of replacing scalar-valued functions by $q$-valued functions, which is extremely simple, provides  a transition from one world, which is the world of differential geometry,  to the world of rings  of operators.
The following table  illustrates  by concrete examples  the fact that this relation between two totally different fields goes deep from one to the other.

\medskip 

\begin{center}
\begin{tabular}{|c|c|}
\hline &  \\
Foliation  & Ring of operators
\\
&\\
\hline &  \\
 Kronecker foliation&  Type II$_{\infty}$ hyperfinite factor  \\
 &  \\
\hline &  \\
Reeb foliation & I$_{\infty} \otimes L^{\infty} (X)$\\
 & \\
\hline &  \\
 Anosov foliation  &  Type III$_1$ hyperfinite  \\
 of $S^*\Sigma$ &  II$_{\infty}\rtimes  \mathbb{R}_+^*$\\
&\\ \hline &  \\
 Flow on two-torus  by & \\
suspension of $\operatorname{diff}_{\theta}$ & \\
$\theta$ Diophantine $\Longrightarrow$ &  Type II$_{\infty}$ hyperfinite\\
$\theta$ Liouville  $\Longrightarrow$ & Type III$_0$, III$_{\lambda}$, III$_1$ can occur\\
 &  \\ \hline
 \end{tabular}

\end{center}

The above table describes natural examples of foliations and the corresponding rings of operators; in its last row, $\operatorname{diff}_{\theta}$ is a smooth diffeomorphism of the circle with rotation number $\theta$ (for the types that occur when $\theta$ is Liouville, see Matsumoto, arXiv:1206.3740).
Somehow the simplest case is the case of a foliation whose space of leaves is still of a classical nature and the prototype of such a situation is the Reeb  foliation of the $3$-sphere.
And in that case, the corresponding ring of operators is not a factor, but  it is the tensor product of a commutative ring of operators by the unique factor of type I$_\infty$; in the table, $X$ is this space of leaves, with the measure class of the smooth measure.

\medskip 
The second simplest instance is the Kronecker  foliation of the two-torus.
And in that case, what one obtains is the hyperfinite factor of type II$_\infty$, provided of course that the rotation angle is irrational. Thanks to the work of Michael Herman\footnote{Michael R. Herman, 
Publications Mathématiques de l'IHÉS (1979), 
Volume  49,    5-233.}
 one can construct a foliation of the two-torus, which topologically is the same as a Kronecker  foliation with a rotation number of Liouville type\endnote{%
A {\it Liouville number} is a specific type of real number that can be approximated ``very well'' by rational numbers. The concept is named after the French mathematician Joseph Liouville, who introduced it in 1844 as part of his work on transcendental numbers.
A real number \( \alpha \) is called a {\it Liouville number} if, for every positive integer \( n \), there exist integers \( p \) and \( q \) (with \( q > 1 \)) such that:
\[
0 < \left| \alpha - \frac{p}{q} \right| < \frac{1}{q^n}.
\]
 This property is much stronger than the usual ability of real numbers to be approximated by rationals, as given by Dirichlet's approximation theorem. Liouville numbers have the following properties:
\begin{itemize}
    \item \emph{Irrationality:} Every Liouville number is irrational.
    \item \emph{Transcendence:} Every Liouville number is transcendental, i.e., it is not a root of any non-zero polynomial with integer coefficients. Liouville constructed the first explicit examples of transcendental numbers using this property.
    \item  \emph{Measure zero:} The set of Liouville numbers is dense in \( \mathbb{R} \), meaning that in every interval \( (a, b) \), there are infinitely many Liouville numbers. In fact the set of Liouville numbers has the cardinality of the continuum;  however, this set has \textit{measure zero}, meaning that ``almost all'' real numbers are not Liouville numbers.
\end{itemize}

A classic example of a Liouville number is the number (defined by Liouville himself):
\[
\alpha = \sum_{k=1}^\infty \frac{1}{10^{k!}} = 0.110001000000000000000001\ldots
\]
This number is constructed so that it can be approximated by rational numbers with extraordinary accuracy. 
The concept of Liouville numbers is closely related to the study of Diophantine approximation, which concerns how well real numbers can be approximated by rationals. While Liouville numbers can be approximated ``too well,'' most real numbers do not satisfy the Liouville condition and are instead subject to results like Khintchine's theorem, which limits the quality of such approximations for almost every real number, as the Thue-Siegel-Roth theorem does for algebraic numbers.},   but whose associated ring of operators  can be of type III   and no longer of type II$_{\infty}$.

\medskip 
Next, the example that comes from the Riemann surfaces  of higher genus is obtained by looking at the geodesics on the Riemann surface, or  the geodesic flow on the unit sphere bundle, which is a circle bundle on the Riemann surface.
This geodesic flow admits a companion foliation, which is called the Anosov foliation, and which has the property that  the associated ring of operators  is the hyperfinite factor of type   III$_1$.
Moreover,  the decomposition of this factor of type III$_1$  into a crossed product of a type II$_{\infty}$   factor   by an action of $\mathbb{R}_+^*$  corresponds geometrically to the fact that the Anosov foliation contains the  horocycle foliation, which is a one-dimensional foliation of the three-dimensional manifold given by the sphere bundle, gives the hyperfinite factor of type II$_{\infty}$, 
and is normalized by the action of the geodesic flow, and of course the crossed  product gives back the Anosov foliation, which is of 
type  III$_1$.

\medskip 

So all of these examples display the interrelation between these two a priori totally unrelated territories, which are on the one side the foliations and on the other side the rings of operators.
And as we shall see later, this correspondence goes quite far, because whereas it was described here only at the measure theory level, it extends to both  the topological  and the smooth levels.
We shall discuss in the next section the topological level and later  in Section \ref{GVCyclic} the smooth level, which involves cyclic cohomology and its pairing with $K$-theory.  It  displays  this amazing relationship  between the Godbillon-Vey  invariant and the flow of weights, which is an invariant of  factors,  using cyclic homology.

\section{Topological  quotients}

In the preceding section, we outlined how to construct a von Neumann algebra representing the space of leaves of a foliation from a measure-theoretic perspective. However, to fully grasp the geometry and topology of these spaces, we must move beyond measure theory and adopt a topological viewpoint.

\medskip

To this end, we employ the dual language of $C^*$-algebras. We recall that a space $X$ is characterized by its algebra of continuous functions, $C(X)$.
Classically, if we are given a quotient space $Q = X/{\sim}$ defined by an equivalence relation on $X$, the algebra of continuous functions on the quotient, $C(Q)$, is simply the subalgebra of $C(X)$ consisting of \emph{invariant} functions. That is, $f \in C(Q)$ if and only if $f(x) = f(y)$ whenever $x \sim y$.

\medskip

Let us test this definition on the circle, viewed as $X = \R/\Z$. We impose an equivalence relation defined by a rotation of angle $\theta$:
$$ x \sim y   \iff  x - y - n\theta \in \Z \quad \text{for some } n \in \Z. $$
If $\theta$ is a rational number, the orbits are finite and closed; the quotient space $Q$ is effectively another circle, and the theory holds.

\medskip

However, if $\theta$ is an \emph{irrational number}, the situation changes drastically. Because the orbits of an irrational rotation are dense in the circle, any continuous function $f$ on $X$ that is constant on the orbits must be constant everywhere. Consequently, the algebra $C(Q)$ collapses to the scalars, $\C$. 
Topologically, this quotient space is trivial: the only open sets are the empty set and the whole space. It is a \emph{pathological} space where points form a sticky mass that cannot be separated. This collapse renders the classical quotient algebra totally useless for distinguishing any geometric features.

\medskip 

To resolve this singularity, we must invert our strategy. Rather than restricting to the subalgebra of invariant functions (which forgets the structure), we define a noncommutative algebra by \emph{extending} $C(X)$. 

\medskip

The core philosophy here is to retain the process of identification itself. Instead of merely asserting that $x$ and $y$ are the same, we keep track of the specific isomorphism (or group element) that identifies them. 
This is analogous to the treatment of vector spaces in linear algebra. Any two vector spaces of the same dimension are isomorphic, but forgetting the specific isomorphisms, and the symmetries between them, would mean discarding the general linear group. Just as the group of symmetries holds deep information about the vector space, the algebra encoding the dynamical identifications holds the geometry of the quotient.

\medskip

Thus, we replace the static, collapsed quotient $Q$ with a dynamical algebra, specifically the crossed product of $C(X)$ by the action of the group identifying the points. This noncommutative structure preserves the full memory of the equivalence relation.

\subsection{Groupoids}

Returning to the problem of providing a robust mathematical structure for singular quotients, we require a concept finer than a standard equivalence relation, one that not only states \emph{that} two objects are equivalent but explicitly remembers \emph{how} and in \emph{how many ways} they are identified.

This concept exists: it is the notion of a \textit{groupoid}. Historically championed by Alexandre  Grothendieck as the natural setting for geometry, the groupoid provides the missing link between the static identification of sets and the dynamic symmetry of groups.

\medskip 

Formally, a groupoid is a small category in which every morphism is invertible. 
Using this definition, we can situate the groupoid on a range connecting two familiar concepts:
\begin{enumerate}
    \item \emph{The group:} If a groupoid has only one object, the set of all morphisms from that object to itself forms a group. Thus, a group is simply a groupoid with a single object.
    \item \emph{The equivalence relation:} At the other extreme, if a groupoid is such that there is \emph{at most one} morphism between any two objects, it reduces to a standard equivalence relation (where $x \sim y$ is a true/false proposition rather than a structured set of maps).
\end{enumerate}
A general groupoid sits between these extremes: it has many objects (like a space) and potentially multiple invertible arrows between them (like a group).

While the definition above describes a generic discrete groupoid, we can easily adapt it to the geometric setting. A \textit{topological} (or \textit{smooth}) groupoid requires that the set of objects and the set of morphisms are themselves topological spaces (or smooth manifolds), and that the structural maps—source, target, composition, and inversion—are continuous (or smooth). In the smooth case one requires the source and target maps to be submersions.

\medskip 

A unified source of examples is the \textit{transformation groupoid}, which arises whenever a group acts on a space. This construction allows us to ``unfold'' the quotient space into a well-behaved structure.

\begin{definition*}[Transformation groupoid]
Let \( G \) be a topological group acting continuously on a topological space \( X \). The transformation groupoid, denoted \( G \ltimes X \) (or \( X \rtimes G \)), is defined as follows:
\begin{itemize}
    \item \emph{Objects:} The points of \( X \), so \( \mathrm{Ob}(X \rtimes G) = X \).
    \item \emph{Morphisms:} The space of arrows is \( \mathrm{Mor}(X \rtimes G) = X \times G \). An element $(x, g)$ represents an arrow starting at $x$.
    \item  \emph{Structure maps:} The source ($s$) and target ($r$) maps are:
    \[
    s(x, g) = x, \quad r(x, g) = g \cdot x.
    \]
    Thus, an arrow $(x, g)$ is a morphism $x \xrightarrow{g} g \cdot x$.
    \item \emph{Composition:} Given morphisms \( (x, g) : x \to y \) and \( (y, h) : y \to z \), their composition is \( (x, hg) : x \to z \).
\end{itemize}
\end{definition*}

This definition naturally extends to smooth actions, yielding a Lie groupoid. 

\begin{example*}
Consider the group \( G = \mathbb{Z} \) acting on the line \( X = \mathbb{R} \) by translation: \( n \cdot x = x + n \).
The transformation groupoid \( \mathbb{R} \rtimes \mathbb{Z} \) consists of:
\begin{itemize}
    \item \emph{Objects:} The real line $\mathbb{R}$.
    \item \emph{Morphisms:} Pairs $(x, n) \in \mathbb{R} \times \mathbb{Z}$, representing the identification of $x$ with $x+n$.
\end{itemize}
While the classical quotient $\mathbb{R}/\mathbb{Z}$ is the circle $S^1$, the groupoid retains the full translation structure.
\end{example*}

With the groupoid structure in place, we can now define the associated noncommutative algebra. The fundamental operation is \emph{convolution}, enabling us to multiply functions on the groupoid in a way that encodes the composition of arrows.

\medskip

In the classical theory of locally compact groups, defining the convolution algebra $L^1(G)$ requires a Haar measure—a translation-invariant way to integrate over the group.
For a general groupoid $\mathcal{G}$, the situation is more subtle. We require, as in the foundational work of Jean Renault, a \emph{Haar system}, which is essentially a continuous family of measures supported on the fibers of the source map $s: \mathcal{G} \to X$, invariant under the arrows. The choice of such a system allows one to define the convolution product.

\medskip

However, in the context of smooth groupoids, one can bypass the ambiguity of choosing a Haar system by utilizing the intrinsic geometry of half-densities. As detailed in Connes's book (\emph{Noncommutative Geometry}, Academic Press,  1994, II.5), one obtains a canonical involutive algebra of smooth, compactly supported half-densities. This construction requires no auxiliary choices and is fully canonical.

\medskip 

To make these ideas concrete without getting lost in technicalities, let us examine two illuminating special cases where the convolution structure becomes transparent.

\subsubsection{The pair groupoid and matrices}
Consider a finite set $X = \{1, \dots, n\}$. The simplest groupoid over $X$ is the \emph{pair groupoid}, where every point is equivalent to every other point. The set of morphisms is simply the Cartesian product $X \times X$, consisting of all pairs $(i, j)$.
A function on this groupoid assigns a complex number $A_{ij}$ to each pair. Such a function is nothing more than an $n \times n$ matrix $A$.
The convolution product of two such functions $A$ and $B$, corresponding to the composition of arrows $(i, k) = (i, j) \circ (j, k)$, is given by:
\[
(A * B)_{ik} = \sum_{j \in X} A_{ij} B_{jk}.
\]
We immediately recognize this as standard matrix multiplication. Thus, the algebra of the pair groupoid is the algebra of matrices $M_n(\C)$. This example demonstrates that noncommutative geometry is a vast generalization of linear algebra, where the ``indices" of the matrices become points in a geometric space.

\subsubsection{Étale groupoids}
A groupoid is called \emph{étale} if the source map is a local homeomorphism. Intuitively, this means the fibers of the map $s: \mathcal{G} \to X$ are discrete sets.
Many examples arising from foliations (specifically, the restriction to a transversal) fall into this category. In this case, the ``integration" over the fibers reduces to a discrete sum, eliminating the need for a continuous Haar system. 
For two functions $f$ and $g$ on an étale groupoid, the convolution is simply:
\[
(f * g)(\gamma) = \sum_{\gamma_1 \circ \gamma_2 = \gamma} f(\gamma_1) g(\gamma_2).
\]
This discrete sum is intrinsic and requires no measure-theoretic choices, providing a clean entry point into the theory.

\subsection{Holonomy groupoid of a foliation}

We now turn to the \textit{holonomy groupoid}, the geometric engine that encodes the noncommutative space of leaves. 
Let $V$ be a smooth manifold of dimension $n$. A \textit{foliation} structure on $V$ is given by an integrable sub-bundle $F \subset TV$ of the tangent bundle. 
Integrability is guaranteed by the property that the Lie bracket of any two vector fields tangent to $F$ remains in $F$ (i.e., $[X, Y] \in \Gamma(F)$ for all $X, Y \in \Gamma(F)$).
By the Frobenius integrability theorem, this condition ensures that through every point $x \in V$, there passes a unique maximal connected submanifold $L_x$ tangent to $F$. These submanifolds are the \textit{leaves} of the foliation.

\medskip

Crucial to the study of this structure is the concept of a \textit{transversal}: a submanifold $T$ that intersects the leaves such that at every intersection point $y \in T \cap L$, the tangent space splits as a direct sum $T_yV = T_yL \oplus T_yT$.

\medskip 

To define the groupoid, we must understand how points of leaves connect to one another via paths. Consider two points $a$ and $b$ lying on the \emph{same} leaf. A \emph{leafwise path} $\gamma$ is a continuous path connecting $a$ to $b$ that remains entirely within the leaf.

\medskip

As we traverse such a path $\gamma$ from $a$ to $b$, we can drag a small transversal section along with us. This process defines a standard geometric transformation: a local diffeomorphism (or, more precisely, a \emph{germ} of a diffeomorphism) from a transversal at $a$ to a transversal at $b$. This map is called the \textit{holonomy} of the path.
Essentially, the holonomy measures how the neighboring leaves twist and turn relative to our central path.

\medskip

This leads to the defining equivalence relation. Two leafwise paths from $a$ to $b$ are said to be \emph{holonomy equivalent} if they induce the identical germ of a diffeomorphism on the transversals.
Note that holonomy is coarser than homotopy: two paths might be topologically distinct (not homotopic) yet induce the same rearrangement of nearby leaves (same holonomy). If the leaf has trivial holonomy, all paths are equivalent.

\medskip 

We define the set $\text{Hol}(a, b)$ as the quotient of the space of leafwise paths from $a$ to $b$ by this equivalence relation. Since composition of paths corresponds to the composition of local diffeomorphisms, this structure naturally forms a groupoid.

\begin{definition*}[The holonomy groupoid]
The holonomy groupoid of a foliation $(V, F)$, denoted by $G(V, F)$, is defined as follows:
\begin{itemize}
    \item \emph{Objects:} The points of the manifold $V$.
    \item \emph{Morphisms:} For any $a, b \in V$, the set of morphisms is empty if $a$ and $b$ lie  on different leaves. If they lie on the same leaf, the morphisms are the elements of $\mathrm{Hol}(a, b)$.
\end{itemize}
\end{definition*}

\begin{figure}[H]
\begin{center}
\includegraphics[scale=0.3]{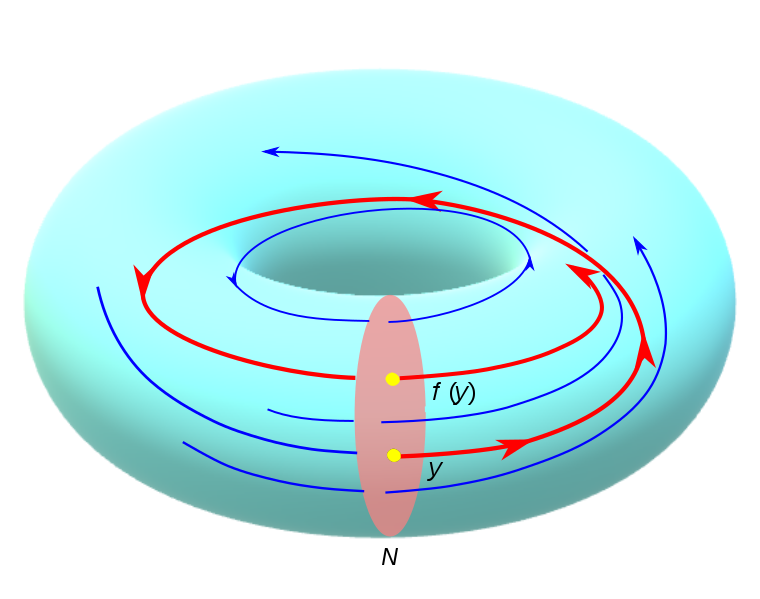}
\end{center}
\caption{The holonomy groupoid of a foliation captures the transverse dynamics of the leaves. Here $N$ is a disk transverse to the leaves and $f$ the holonomy of the leafwise path from $y$ to $f(y)$, the map between transversals defined in the text. (Lantonov, Wikimedia Commons, CC BY-SA 4.0)}
\end{figure}

Remarkably, $G(V, F)$ is not merely an algebraic object; it admits the structure of a smooth manifold of dimension $\dim(V) + \dim(L).$\footnote{This manifold can be \emph{non-Hausdorff} and the treatment of smooth functions requires care.}

\medskip

To render the theory computationally tractable, it is often advantageous to reduce this large manifold to a discrete skeleton. We fix a \emph{complete transversal} $N$,  namely a transversal intersecting every leaf of the foliation.
We then define the \emph{étale groupoid}, denoted $G^N(V, F)$, as the restriction of the full holonomy groupoid to the objects in $N$.
Because $N$ is transverse to the foliation, the fibers of this restricted groupoid are discrete (the groupoid is étale).

\medskip

While the geometric space $N$ is much smaller than $V$, the resulting étale groupoid $G^N(V, F)$ is \emph{Morita equivalent} to the full groupoid $G(V, F)$. This implies that they share the same representation theory and, crucially, their associated operator algebras are Morita equivalent. Thus, complete transversals encode the complete noncommutative invariants of the foliation.

\section{Geometry  and topology of  noncommutative tori}

\label{NCTorus1}

\begin{quotation}
\noindent {\it ``The career of a young theoretical physicist consists of treating the harmonic oscillator in ever-increasing levels of abstraction.'' }\\
--- Sidney Coleman
\end{quotation}

 The noncommutative torus is  the `harmonic oscillator' of a young noncommutative geometer. It is   one of the most intensively studied noncommutative spaces,  first mostly studied as a noncommutative topological/smooth  space, and more recently as a noncommutative complex or Riemannian manifold.   Yet there are still many things that we don't know about it.  At the same time  
 the noncommutative torus   provides  a testing ground to check  ideas and techniques of noncommutative
geometry. One interesting feature of a noncommutative torus is that   it can be defined in many different ways, for example,  as the  foliation algebra of the Kronecker foliation of the torus, up to Morita equivalence, or as  the crossed  product algebra of the action of the integers by rotations of the circle, or purely algebraically by generators  and relations. 
They are also intimately tied up with the Heisenberg commutation relation of quantum mechanics and we shall first describe these various presentations.

 \medskip

  \begin{figure}[H]
\begin{center}
\includegraphics[scale=0.5]{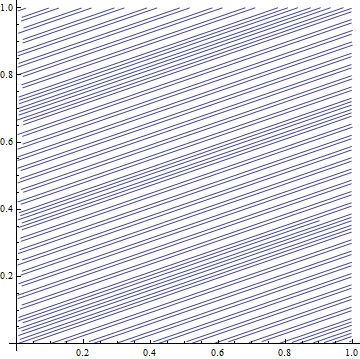}
\end{center}
\caption{The leaves of a Kronecker foliation for irrational $\theta$}
\end{figure}

\medskip 

\subsection{The Kronecker foliation}
  
 Let $\theta$ be a real number. We will explore the {\it Kronecker foliation}  of the 2-torus  $\mathbb{T}^2$, which is the quotient space obtained by dividing the 2-dimensional real plane $\mathbb{R}^2$ by the lattice formed by integer translations $\mathbb{Z}^2$.
   The Kronecker foliation $F_\theta$ of $\mathbb{T}^2$ is defined by the integral curves of a specific differential equation: $dy = \theta dx$. In simpler terms, these integral curves trace out the solution curves of the differential equation  on the torus. Now, it is important to note that the behavior of the foliation depends on the nature of the parameter $\theta$.

\medskip

When $\theta$ is a rational number, each leaf of the foliation is compact and takes the form of a circle. In other words, the integral curves form closed loops, resulting in circular leaves. However, when $\theta$ is irrational, the leaves of the foliation are homeomorphic (topologically equivalent) to the real line $\mathbb{R}$ and are densely distributed throughout the torus $\mathbb{T}^2$.

\medskip
For the purpose of our discussion, let us assume that $\theta$ is an irrational number. In this case, the leaves of the foliation are simply connected,  and  there is no holonomy associated with the foliation. Since each leaf is simply connected, two leafwise paths with the same ends are homotopic, hence holonomy equivalent: every leafwise loop has trivial holonomy. The holonomy groupoid $G(\mathbb{T}^2,F_\theta)$ is the transformation groupoid 
$$
G(\mathbb{T}^2,F_\theta)=\mathbb{T}^2\rtimes \R,  \  \ s((x,y),t)=(x,y), \  \ r((x,y),t)= (x+t,y+t \theta).
$$

\medskip

To describe an \'etale holonomy groupoid associated with this foliation, let us establish a complete transversal. We can choose the image of the $y$-axis under the projection map from $\mathbb{R}^2$ to $\mathbb{T}^2$ as our transversal. By doing so, we have a reference set of points that intersect each leaf of the foliation. With this setup, it becomes apparent that the \'etale holonomy groupoid is equivalent to the transformation groupoid resulting from the action of the integers ($\mathbb{Z}$) on the circle ($\mathbb{T}=\R/\Z$) through translation by $\theta$. The irrationality of $\theta$  ensures that each element of $\mathbb{Z}$ generates a distinct transformation within the groupoid, representing the movement along the integral curves induced by the foliation.

\vskip 0.7cm

  \begin{figure}[H]
\begin{center}
\includegraphics[scale=0.8]{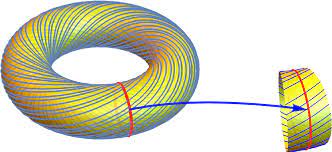}\\
\end{center}
\caption{Noncommutative torus as  the convolution algebra of the holonomy groupoid of the Kronecker foliation, up to Morita equivalence.}
\end{figure}

In summary, the Kronecker foliation of the 2-torus $\mathbb{T}^2$ provides a visual representation of integral curves obtained from a differential equation. The nature of the parameter $\theta$ determines the shape and distribution of the leaves: circles for rational $\theta$ and dense real lines for irrational $\theta$. When considering irrational $\theta$, the leaves are simply connected, and no holonomy exists. Describing the étale holonomy groupoid involves establishing a complete transversal and relating it to the transformation groupoid. Different choices of transversals $T_j$ give by construction Morita equivalent algebras, and the bimodules describing the Morita equivalences are geometrically described by the subset of the holonomy groupoid $G(\mathbb{T}^2,F_\theta)$ obtained by the conditions 
\begin{equation}\label{fpmodules}
G_{T_1,T_2}:=\{\gamma\in G(\mathbb{T}^2,F_\theta)\mid s(\gamma)\in T_1, \ r(\gamma)\in T_2\}.
\end{equation}
This construction was originally performed in the Comptes Rendus  note\footnote{A. Connes, $C^*$-algèbres et géométrie différentielle.  C. R. Acad. Sci. Paris Sér. A-B 290 (1980), no. 13, A599--A604.}  and in the 1982 survey\footnote{A. Connes, A survey of foliations and operator algebras. Operator algebras and applications, Part 1 (Kingston, Ont., 1980), Proc. Sympos. Pure Math. 38, Amer. Math. Soc., Providence, RI, 1982, 521-628.}, and gave a complete geometric description of the finite projective modules forming the $K$-theory of the $C^*$-algebra   $A_{\theta}$. The most striking instance of such a finite projective module is the Schwartz space $\mathcal S(\R)$, and we invite the reader to find a choice of $T_1,T_2$ such that $G_{T_1,T_2}\simeq \R$.

 \medskip
 
 \subsection{Irrational rotations}
 We have just seen that an \'etale holonomy groupoid for the Kronecker foliation is the transformation groupoid resulting from the action of the integers ($\mathbb{Z}$) on the circle ($\mathbb{T}=\R/\Z$) through translation by $\theta$.
This is our original  example of  quotienting a circle by irrational rotations.  Let us see how the noncommutative quotient construction works in this case. Without going into technical details, the noncommutative quotient space $\mathbb{T} / \mathbb{Z}\theta$  is described by the crossed product algebra 
$ C(\mathbb{T}) \rtimes \mathbb{Z}.$
 The best way to describe this fusion or twistedness is to take generators of the two algebras, $U$ for $C(\mathbb{T})$   and $V$ for
$\mathbb{C} [\mathbb{Z}]$,  and see how they multiply within the bigger algebra.  Then one checks that  instead of $UV =VU$, we have the relation 
$$VU = \lambda UV, \  \  \lambda = e^{2\pi i \theta}.$$ This shows of course that the algebra is noncommutative. The involution is uniquely determined so that these generators  are unitaries, \ie one has $U^*=U^{-1}$ and $V^*=V^{-1}$. So now what does this noncommutative involutive algebra  tell us about quotienting a circle by irrational rotations?  First of all, we notice that we have two generators $U$ and $V$, which indicates that we have a two-dimensional noncommutative space. At first it sounds quite strange. We started with  a one-dimensional space, a circle, divided it into small pieces and now glued them to obtain a two-dimensional object! This of course never happens in the classical world of spaces and it means there is a host of information hidden in the quotient space that is only accessible through noncommutative  geometry techniques.

\medskip 

As we said before,  had we picked a {\it rational}  $\theta$,   then the classical quotient would be adequate and just fine. Indeed in this case $\mathbb{T} /\mathbb{Z}\theta$ is homeomorphic to a circle, and the   algebra
$C(\mathbb{T}) \rtimes \mathbb{Z},$ although  noncommutative in general,  is  Morita equivalent  to the commutative  algebra $C(\mathbb{T}^2)$ of functions on a two-torus, as we shall see below (the second circle comes from the subgroup $q\mathbb{Z}$, which acts trivially when $\theta = \frac{p}{q}$). This contrasts with a general phenomenon, since here every point has the stabilizer $q\mathbb{Z}$: anytime the group acts freely and properly and the classical quotient is a reasonably  nice space,  the algebra of the noncommutative quotient is Morita equivalent to the classical quotient. 
Morita equivalent algebras  share many properties and are considered, as noncommutative spaces, more or less the same. In fact this suggests  that a better definition of a category of noncommutative spaces would be a category of noncommutative algebras with {\it Morita equivalences}  between them as ``isomorphisms".

\medskip

\subsection{The  $C^*$-algebra $A_{\theta}$}

The so-called {\it canonical commutation relation} (CCR) of
quantum mechanics  
$$qp-pq=  i\hbar $$ relates the quantum mechanical position operator $q$ and
the momentum operator $p$. This relation can be realized by unbounded selfadjoint operators
but  has no representation by   bounded operators.  In fact the selfadjoint unbounded operators $q, \, p: L^2 (\mathbb{R}) \to L^2 (\mathbb{R})$
defined  by $(qf)(x)=x f(x)$ and $(p f)=  \frac{h}{2\pi i}
\frac{df}{dx}$  are easily seen to satisfy this relation. This is known as the Schr\"odinger representation of CCR. In his article ``Quantenmechanik und Gruppentheorie''\footnote{H. Weyl, Quantenmechanik und Gruppentheorie. Z. Phys. 46 (1927), no. 1-2, 1-46.} and, about a year later, in his fascinating book {\it The Theory of Groups and Quantum Mechanics}, first published in German in 1928,  Hermann  Weyl
proposed an {\it integrated}  form of the commutation relation. 
In fact, if we  let   $U_t = e^{itp}$  and  $V_s =  e^{isq}$ be the one-parameter groups of unitary operators generated by the selfadjoint operators
$p$ and $q$,  then, using the canonical commutation relation, it is easy
to check that these unitary operators satisfy the  relation
$$ V_s U_t = e^{- i \hbar st}\, U_t V_s,$$
for all real numbers  $s, t.$  Thus $U_t$ and $V_s$  do not commute, unless $\hbar st$ is an integer multiple of $2\pi$. We can pick some real numbers $s, t$ and write the above relation as 
\begin{equation}
VU = \lambda UV, \label{NCtorus}
\end{equation}
with $U= U_t, \, V= V_s$ and $\lambda = e^{2 \pi i \theta},$ where $2\pi\theta = -\hbar st$.  The algebraic noncommutative torus, denoted  by $ \mathcal{O}(\mathbb{T}_{\theta}^2)$,  is this involutive  algebra generated over the complex numbers by these two unitary variables $U, V$. It has, however, many other different incarnations, depending on at what level of regularity  we choose to  probe it.

\medskip 

Let us explain this last point a bit  more. In fact,  as we saw before, a  classical space can be described by various kinds of algebras of functions on the space, depending on the type of space and how deep we need to probe it. Thus we have algebras of  polynomial functions,  analytic functions, smooth functions, continuous functions and measurable functions, suitable for algebraic, analytic, smooth, topological, and measurable spaces, respectively.   There is a 
similar regularity hierarchy at work for  noncommutative spaces  and  they can also be  represented  by   noncommutative algebras of functions  of various degrees of regularity: 
$$ \text{\it algebraic $\subset$ smooth $\subset$
 continuous $\subset$ measurable},$$ with subtle differences between them.    
  We  follow this  idea to describe noncommutative tori $\mathbb{T}_{\theta}^2$ at various levels of regularity through a sequence of algebras   
$$ \mathcal{O}(\mathbb{T}_{\theta}^2) \subset C^{\infty}
(\mathbb{T}_{\theta}^2) \subset  C (\mathbb{T}_{\theta}^2)  \subset W  (\mathbb{T}_{\theta}^2)$$
 representing  algebraic, smooth, continuous, or measurable  functions on   them.   
 For example, as a noncommutative topological space,  the noncommutative torus is the {\it universal} unital  $C^*$-algebra
$A_{\theta} = C (\mathbb{T}_{\theta}^2)$
generated by unitaries $U $ and $V$ subject to the relation \eqref{NCtorus}. Now let us emphasize again that this relation was discovered in quantum mechanics by Hermann Weyl first. 
By  universality,  of course,  we mean the following property:    given any  unital $C^*$-algebra $B$ with two unitaries $u$
and $v$ satisfying
$vu=\lambda uv$, there exists a unique unital $C^*$-algebra morphism
$A_{\theta} \to B$ sending $U  \mapsto u$ and $V \mapsto v$. 

\medskip

 \begin{figure}[H]
\begin{center}
\includegraphics[scale=0.25]{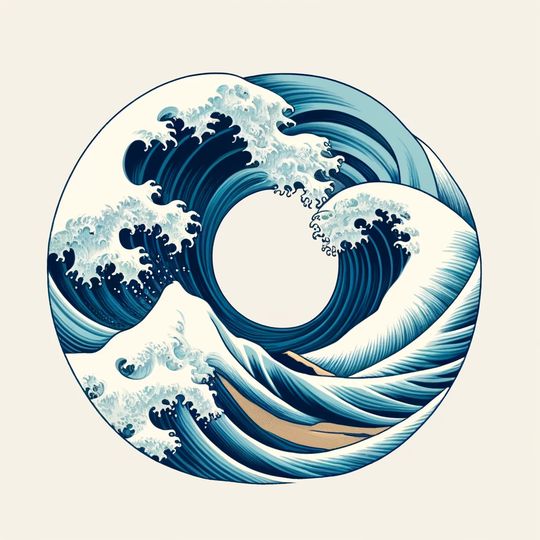}
\end{center}
\caption{This is not a  noncommutative torus.}
\end{figure}

Now  when  $\theta$ is an integer,   basic  Fourier analysis  shows that we obtain the commutative algebra $C(\mathbb{T}^2)$ of continuous functions  on the two-torus. 
  In general,  when $\theta$ is rational,  the noncommutative space  $A_{\theta} = C( \mathbb{T}_{\theta}^2)$ is a kind of algebra we can call {\it almost commutative}. That is, they are not far from being commutative. 
To get a feeling for these algebras, let us then assume   $\theta =\frac{p}{q}$  is  a rational
number,  where  $p$ and $q$ are relatively prime and $q>0$. Then  $A_{\theta}$ has a finite-dimensional representation $U\mapsto v$, $V\mapsto u$ by $q \times q$ matrices 
\begin{equation} \label{nctr2} u= \left( \begin{array}{ccccc}
1 & 0 &\cdots  & \cdots &0\\
0 & \lambda & 0 &\cdots &0 \\
0 & 0 & \lambda^2 &\cdots &0\\
\cdots\\
0 &  \cdots & \cdots &0 &\lambda^{q-1} \end{array} \right), \quad
v=  \left( \begin{array}{ccccc}
0 & 0 &\cdots  & \cdots &1\\
1 & 0 & 0 &\cdots &0 \\
0 & 1& 0 &\cdots &0\\
\cdots\\
0 &  \cdots & \cdots &1 & 0 \end{array} \right).
\end{equation}
These matrices satisfy  the relations
\begin{equation}
\label{nctr1}
 uv=\lambda vu, \quad \quad u^q=v^q=1.
 \end{equation}
The extra relations  $u^q=v^q=1$ mean that the algebra generated by $u, v$, the so-called {\it clock and shift operators},   is not a noncommutative torus, but only a shadow of it, that is, a representation of it. It is easy to convince ourselves that they generate the algebra $M_q(\mathbb{C})$ of $q \times q$ matrices. In  fact the $q^2$ elements $u^i v^j, i, j=1, \dots, q,$ form a basis for this algebra, and any matrix $a$ can be expressed as 
$$ a=\sum a_{ij}u^iv^j.$$
So we have a new basis to represent matrices  that is quite distinct from the standard basis of matrices. This is like the Fourier basis, which is widely used to represent periodic functions.

\medskip

In general one can  show that ${A}_{\frac{p}{q}}$
 is isomorphic to the space of continuous  sections of the  endomorphism bundle  of a vector bundle of rank $q$ over the torus
 $$ {A}_{\frac{p}{q}} \simeq  C (\mathbb{T}^2, \,
 \text{End} (E)).$$
This result classifies the noncommutative tori for rational values of  the parameter  $\theta$: $A_{\frac{p}{q}}$ and $A_{\frac{p'}{q}}$ are isomorphic exactly when $p'\equiv\pm p\pmod q$, the invariant being the commutator $e^{\pm2\pi i\bar p/q}$ (with $p\bar p\equiv1\pmod q$) of the monodromy of $\text{End}(E)$, equivalently $c_1(E)$ modulo $q$.  In particular it follows that the rational noncommutative torus is {\it Morita equivalent}  to the commutative torus. 

\medskip 

What is Morita equivalence? It is simply the statement that these two algebras have equivalent categories of left modules, and from this it follows, by general arguments, that they have    the same  $K$-theory  and the same Hochschild  and cyclic homology theories, while they are not isomorphic as algebras.  The point is that $K$-theory, Hochschild and cyclic theories all can be formulated in terms of the category of modules over an algebra rather than the algebra itself. And that is why they are so flexible, we say invariant, with regard to Morita equivalence. 
By the way, the  vector bundle $E$ is flat, being a   quotient  of the trivial bundle  $\mathbb{T}^2 \times \mathbb{C}^q$ by the action of the cyclic group  $\mathbb{Z}_q$, but it is not  trivial itself. 
Notice that  $U^q$ and $V^q$  commute with each other and  in fact  are in the center of the algebra and generate the center.  This shows that the center   is just the classical torus:
  $$ Z (A_{\frac{p}{q}})   \simeq C(\mathbb{T}^2). $$

\medskip 

 For irrational $\theta,$  $A_{\theta}$ is a far more complicated algebra;  for example it is a simple algebra in the sense that it has no non-trivial two-sided (closed) ideal, and it has no   finite-dimensional representation. This is a reflection of the fact that in this case the rotation by  $\theta$ is an ergodic action on the circle and each orbit is dense.  There is, however, a faithful representation that always works and is quite useful. 
 Consider the unitary operators
$U,  V: L^2 ( S^1) \to  L^2 ( S^1)$ defined by
\begin{equation}\label{qmtnct1}
(U  f)(x)= e^{2 \pi i x}f(x),  \quad \quad (V f)(x)= f(x+\theta).
\end{equation}
Here we think of $S^1$ as $\mathbb{R} /\mathbb{Z}$ with its canonical normalized Haar
measure.
They  clearly satisfy the relation  $VU=\lambda UV$, and the  $C^*$-algebra 
generated by $U$ and $V$ is isomorphic to $A_{\theta}$. 

\medskip

The structure of $A_{\theta}$ strongly  depends on $\theta$. Of course, for
any integer $n$,
$A_{\theta +n}\simeq A_{\theta}, $ and for $\theta =0$   simple Fourier theory shows that $A_{0}$ is isomorphic
to the algebra $C(\mathbb{T}^2)$ of continuous functions  on the 2-torus.   We  also have the isomorphism
$A_{\theta}\simeq A_{1- \theta}$ induced by the map sending $U \mapsto
V$ and $V\mapsto U$. Thus we can restrict the range of $\theta$ to $[0,
\, \frac{1}{2}]$. It is known that for distinct  $\theta $  in this range the algebras $A_{\theta}$ are mutually non-isomorphic.
It is also known that for {\it irrational}  $\theta$,
$A_{\theta}$ is a simple $C^*$-algebra, i.e., it has no non-trivial closed two-sided ideal. In particular it has no finite-dimensional representation.

\medskip 

\subsection{The smooth structure  $C^{\infty}
(\mathbb{T}_{\theta}^2)$}
The  $C^*$-algebra $A_{\theta}$ captures the topology of the noncommutative torus pretty well. But how about its smooth structure?  In fact there is a  dense $*$-subalgebra $\mathcal{A}_{\theta}
\subset A_{\theta}$ that deserves to be called the algebra of {\it `smooth
functions'} on the noncommutative torus\footnote{A. Connes, $C^*$-algèbres et géométrie différentielle.  C. R. Acad. Sci. Paris Sér. A-B 290 (1980), no. 13, A599--A604.}. It is simply defined as those  elements 
$$ a =\sum_{(m, n)\in \mathbb{Z}^2} a_{mn} U^m V^n$$
where $(a_{mn})  \in \mathcal{S} (\mathbb{Z}^2)$ is a rapidly
decreasing \index{Schwartz space} {\it Schwartz class} sequence. By definition this means
\begin{equation} \label{radefunc}
 \underset{m, n \in \mathbb{Z}}{\text{sup}} (1+m^2 +n^2)^k \,|a_{mn}| < \infty \quad \text{for all}
\quad k \in \mathbb{N}.
\end{equation}
Notice that for $\theta =0$, condition  \eqref{radefunc} on the \index{Fourier transform} Fourier  coefficients of  a function  $f \in C(\mathbb{T}^2)$
 is necessary and sufficient for $f$ to be in $C^{\infty} (\mathbb{T}^2)$. This is one reason  to call
 $\mathcal{A}_{\theta}$ the algebra of smooth functions on the
 noncommutative torus and justifies the notation $C^{\infty}
(\mathbb{T}_{\theta}^2).$

\medskip

How can we do differential and integral calculus on a noncommutative torus as one does on  smooth manifolds, or define analogues of de Rham cohomology? 
How can we develop differential geometry, define metrics and curvature, and state and prove
 a Gauss-Bonnet-type theorem for the noncommutative torus? 
In the remainder of this section   we aim to address some of these questions.  

\medskip

As far as integration goes, there is a perfect analogue of the Haar measure for the noncommutative torus. In fact it can be easily checked that the formula 
\begin{equation} \varphi_0 \Big(\sum_{m, n} a_{m n} U^m V^n\Big) = a_{00}   \label{trace1}
\end{equation}
defines  a faithful positive trace on  $C^{\infty}
(\mathbb{T}_{\theta}^2).$  
That is, for all smooth elements $a, b, $ we have
  $$ \varphi_0 (ab)= \varphi_0 (ba), \quad \text{ and}\quad   \varphi_0 (aa^*)> 0,  \quad  \text{if} \,\,a\neq 0.$$
This trace can be extended to all of $A_{\theta}$ and plays the role of integration on this noncommutative space. 
What about  differentiation?  Let us recall that a {\it derivation} on  an algebra $A$ is a $\mathbb{C}$-linear map $\delta: A \to A$ such that
$\delta (ab) = a \delta (b) + \delta (a) b$ for all $a, b \in A$. 
Notice that a derivation is  determined by its values on  a set of
generators for the algebra.  Now it is easy to  see that the  following formulas
define derivations  $\delta_1, \delta_2 :  \mathcal{A}_{\theta} \to
\mathcal{A}_{\theta}$:  
$$ \delta_1 (U)  =  U, \quad \quad \delta_1 (V)= 0, $$
 $$\delta_2 (U) =   0, \quad \quad \delta_2 (V)= V.$$
The trace $\varphi_0$ defined by \eqref{trace1} has a beautiful invariance property in the form
$$\varphi_0 (\delta_i (a))=0,   \quad i=1, 2,$$
which is
the noncommutative analogue of the  invariance property of the Haar measure for the torus. 
Note that $\delta_1$ and $\delta_2$ satisfy $\delta_i (a^*)= -\delta_i(a)^*$ for all
$a \in \mathcal{A}_{\theta}, i=1, 2.$ These derivations commute with each other and generate  a continuous  action of the 2-torus
$\mathbb{T}^2$ on $A_{\theta}$.  

\medskip

So far, we have discussed the noncommutative torus as a  noncommutative topological space, represented by the $C^*$-algebra $A_{\theta}$, and as a noncommutative smooth manifold, represented by the algebra $\mathcal{A}_{\theta}$. We can also use the faithful trace $\varphi_0$ on $A_{\theta}$ and a GNS representation to obtain a von Neumann algebra that represents the measure theory of the noncommutative torus. The von Neumann algebra in this case, for $\theta$ irrational,  turns out to be the hyperfinite type II$_1$ factor. The hyperfinite factor of type II$_\infty$ obtained earlier in this chapter from the Kronecker foliation is this factor tensored with the bounded operators on a separable Hilbert space, by the Morita equivalence between the holonomy groupoid of a foliation and its reduction to a complete transversal.

\medskip 

However, tori have a much more interesting structure as elliptic curves and as complex manifolds. In fact, they can carry uncountably many distinct complex structures, in sharp contrast to their smooth structure, which is unique. Any lattice $\Lambda$ in the plane defines a complex curve $\mathbb{C}/\Lambda$, and the moduli space of such curves is the so-called \textit{modular curve}, which is the quotient space $\mathbb{H}/\Gamma$, where 
$\Gamma = SL_2 (\mathbb{Z})$ is the group of integral unimodular $2 \times 2$ matrices acting on the Poincar\'e upper half-plane $\mathbb{H}$ by Möbius transformations.
One of the great insights of Riemann in his memoir of 1857\footnote{Bernhard Riemann, \textit{Theorie der Abel’schen Functionen}, Journal für die reine und angewandte Mathematik 54 (1857), 101–155.}, building on and vastly expanding the works of Abel and Jacobi,  was that the complex structure of a Riemann surface is fully captured by its field of meromorphic functions. More precisely, Riemann surfaces $\Sigma_1$ and $\Sigma_2$ are isomorphic (biholomorphically) if and only if their  fields of meromorphic functions  $\mathcal{M}(\Sigma_1)$ and $\mathcal{M}(\Sigma_2)$ are isomorphic as extensions of $\mathbb{C}$. Thus   compact   Riemann surfaces are isomorphic if and only if they are birationally isomorphic. For complex 
tori $\mathbb{C}/\Lambda$ this field turns out to be a quadratic extension 
$$ y^2 = 4x^3-g_2 x-g_3$$
of the field of rational functions on the Riemann sphere. Here the complex numbers $g_2$ and $g_3$ can be expressed as Eisenstein series in terms of the  lattice $\Lambda$. It is an interesting problem to extend this to the noncommutative torus and define something like the (skew) field of meromorphic functions on it and to classify all possibilities. This problem is as yet unsolved, but there  has been some progress on understanding the complex  structures on noncommutative tori that we shall briefly discuss next. 

\medskip 
To define a complex structure on the noncommutative torus, we introduce a complex parameter \( \tau \) (with \( \text{Im}(\tau) > 0 \)), analogous to the complex structure  of a classical torus viewed as a quotient of the complex plane by a lattice. To any  such $\tau = \tau_1+i\tau_2$,  we can associate 
a complex structure on the noncommutative two-torus by defining
\[ \partial = \delta_1 + \bar \tau \delta_2, \qquad \partial^*=  \delta_1 + \tau \delta_2. \]
To the conformal structure defined by $\tau$   corresponds a  positive
Hochschild  2-cocycle on  $\mathcal{A}_{\theta}$ given by 
\[ \psi (a, b, c)=- \varphi_0 (a\partial b \partial^* c).\]

We note that   $\partial$ is an unbounded operator on  $\mathcal{H}_0 = L^2(A_{\theta}, \varphi_0)$ and $\partial^*$ is
 its formal adjoint. Here $\mathcal{H}_0$ is the Hilbert space of the GNS construction defined by the standard trace $\varphi_0$ on $\mathcal{A}_{\theta}$. The analogue of the space of $(1,0)$-forms on the ordinary two-torus
is defined to be the Hilbert space completion of the space of finite sums $\sum a \partial b$, $a,b
\in \mathcal{A}_{\theta}$, with respect to the inner product 
\[ \langle a, b  \rangle  = \varphi_0(b^*a), \qquad a,b \in A_{\theta}, \]
and it is denoted by
$\mathcal{H}^{(1,0)}$. 
We can view the operator $\partial$ as an unbounded operator from $\mathcal{H}_0$ to  $\mathcal{H}^{(1,0)}$. 
 We can then construct an  even spectral triple  by considering the 
left action of $A_{\theta}$ on the 
Hilbert space
\[   \mathcal{H} = \mathcal{H}_0 \oplus \mathcal{H}^{(1,0)},\]
and the operator
\[ D=
\left(\begin{array}{c c}
0 & \partial^* \\
\partial & 0
\end{array}\right)
: \mathcal{H} \to \mathcal{H},\]
 while  the grading is given by 
 \[\gamma =  \left(\begin{array}{c c}
 1 & 0  \\
0 & -1
\end{array}\right) : \mathcal{H} \to \mathcal{H}.
\]
 Thus the Dirac  Laplacian has the  form:
\[
\triangle := D^2 =  \left(\begin{array}{c c}
 \partial^*\partial & 0  \\
0 & \partial  \partial^*
\end{array}\right),
\]
where
\[
\partial^*\partial = \delta_1^2 + 2 \tau_1 \delta_1 \delta_2 + |\tau|^2 \delta_2^2
\]
is the scalar Laplacian.

\medskip
Now we can conformally perturb  the line element defined by $D$  by choosing a smooth
selfadjoint element $h=h^* \in \mathcal{A}_{\theta}$, and define a linear functional
$\varphi$ on $A_{\theta}$ by
\[\varphi (a)= \varphi_0 (ae^{-h}), \qquad a \in A_{\theta}.\]
In fact, $\varphi$ is a positive linear functional which is not in general a trace; however,
it is a twisted trace, and satisfies the KMS condition at $\beta = 1$ for the
one-parameter group $\{\alpha_t \}$, $t \in \mathbb{R}$, of inner automorphisms
$\alpha_t= \Delta^{-it}$ where the modular operator for $\varphi$ is given by
\[\Delta(x)=e^{-h}xe^{h}. \]
The one-parameter group of automorphisms $\alpha_t$ is generated by the derivation
$- \log \Delta$ where
\[
\log \Delta (x) = [-h,x], \qquad x \in \mathcal{A}_{\theta}. 
\]

We  define a new inner product $\langle \, , \, \rangle_{\varphi}$ on $A_{\theta}$ by
\[ \langle a,b  \rangle_{\varphi} = \varphi(b^*a), \qquad a,b \in A_{\theta}. \]
The Hilbert space obtained from completing $A_{\theta}$ with respect to this
inner product will be denoted by $\mathcal{H}_{\varphi}$.
Now we can  view the operator $\partial$ as an unbounded operator from $\mathcal{H}_\varphi$ to  $\mathcal{H}^{(1,0)}$ 
and denote it by $\partial_\varphi$.  We can then construct an even spectral triple by considering the 
left action of $A_{\theta}$ on the 
Hilbert space
\[   \mathcal{H} = \mathcal{H}_\varphi \oplus \mathcal{H}^{(1,0)},\]
and the operator
\[ D=
\left(\begin{array}{c c}
0 & \partial_\varphi^* \\
\partial_\varphi & 0
\end{array}\right)
: \mathcal{H} \to \mathcal{H}.\]
Then  the \emph{Laplacian} has the following form:
\[
\triangle := D^2 =  \left(\begin{array}{c c}
 \partial_\varphi^*\partial_\varphi & 0  \\
0 & \partial_\varphi \partial_\varphi^*
\end{array}\right).
\]

The perturbed scalar Laplacian
\[
\partial_\varphi^* \partial_\varphi: \mathcal{H}_\varphi \to \mathcal{H}_\varphi
\] 
 is now the flat Laplacian $\partial^*\partial$ followed by right multiplication by $e^{h}$, which is not of the form of left multiplications composed with derivations. However, it 
is anti-unitarily equivalent to
\[k \partial^* \partial k :\mathcal{H}_0 \to \mathcal{H}_0,\] 
where $k:= e^{h/2}$ acts on $\mathcal{H}_0$ by left multiplication. In a similar manner,  the Laplacian on $(1, 0)$-forms,  
 $\partial_\varphi \partial_\varphi^*: \mathcal{H}^{(1, 0)} \to \mathcal{H}^{(1, 0)} $, is anti-unitarily equivalent to 
\[\partial k^2 \partial^* : \mathcal{H}^{(1,0)} \to \mathcal{H}^{(1,0)},\]
where $k^2$ acts by left multiplication.

\medskip

Now we come to the core of this section, which is about the geometry and topology of a noncommutative torus. The easiest way to understand the issues involved is to try to answer the following question:  can we formulate and prove a Gauss-Bonnet-type theorem for the noncommutative torus? Let us recall that the Gauss-Bonnet theorem is the statement that for any two-dimensional  closed oriented Riemannian manifold 
$\Sigma$ we have
\begin{equation}
\chi (\Sigma)  = \frac{1}{2 \pi}\int_{\Sigma} K dA,  \label{GB}
\end{equation}
where $K$ is the Gauss curvature, $dA$ is the area  form, both defined using  the Riemannian metric,   and $\chi(\Sigma)$ is the Euler characteristic of $\Sigma$ defined  as the alternating sum of the dimensions of the homology groups of $\Sigma$
\begin{equation} \chi(\Sigma) = \dim (H_0) -  \dim (H_1) +  \dim (H_2). 
\end{equation}

The Gauss-Bonnet theorem is an example of a series of remarkable results  in mathematics that relate the geometry of a shape, like its total curvature  as it appears on the right-hand side of \eqref{GB}, to its topology, like its Euler characteristic that appears on the left-hand side. Apart from their importance in mathematics,  these types of results have found many applications to  condensed matter physics, gauge theory, the quantum Hall effect, and topological phases of matter lately.  

\medskip Now we can ask  the question: is there an analogue of \eqref{GB} for the noncommutative torus? To have such an analogue we must have a notion of integration, which we have in the trace $\varphi_0$, but  we see that everything else is  missing. What is the Euler characteristic of the noncommutative torus, what is the metric, what is the curvature of this metric and what is the area form? We shall try to answer these questions one by one and then at the end state a result like \eqref{GB} for noncommutative tori.

\medskip 

Let's first consider the Euler characteristic. At first glance, it might seem feasible to define singular homology groups for a noncommutative algebra by dualizing the standard definitions, which start by mapping simplices into a space. However, this approach is not effective, and we need to find an alternative method. For topological spaces, there are various ways to define homology groups, and it is a well-established theorem that for sufficiently nice spaces, all these homology groups are isomorphic. 

\medskip

So, which approach should we choose that has the potential to extend to noncommutative algebras?
Among all these methods, topological $K$-theory has the simplest and most straightforward extension to noncommutative algebras. If we focus on categories of topological algebras, such as Banach algebras or similar structures, the main theorem of topological $K$-theory, the Bott periodicity theorem, extends to these noncommutative algebras.

\medskip

Now, what is this topological $K$-theory, and why is it easily extendable to noncommutative spaces? In topological $K$-theory, as opposed to algebraic $K$-theory, there are just two groups, 
$K_0$ and $K_1$. 
Using  these groups,  we can recast  the Euler characteristic  as 
$$ \chi(\Sigma) =  \text{rank} \, K_0 (\Sigma)  - \text{rank}\, K_1 (\Sigma). $$
Let us  now consider  $K_0$, which classifies complex vector bundles over a topological space $X$.  Is there a way to define vector bundles over a noncommutative algebra? The answer is yes, 
and it is provided by the Serre-Swan theorem, which we explain next.\endnote{Serre proved this result for algebraic vector bundles over affine varieties in the 1950s, followed by Swan's theorem, which proves a similar result for topological vector bundles over compact Hausdorff spaces. In its later extension to affine schemes, Serre's result is as follows: Let \( X = \mathrm{Spec}(A) \) be an affine scheme, where \( A \) is a unital commutative ring. The {\it global  section functor} defines an equivalence of categories   between the following categories:  
\begin{enumerate}
    \item  The category  of finitely generated projective \( A \)-modules.
    \item The category of  algebraic vector bundles on \( X \).
\end{enumerate}   } 

\medskip 

Let $X$ be a compact Hausdorff  space. Given a vector bundle $V$ over $X$, let  $E = \Gamma (X, V)$ denote the space of continuous sections of $V$. It is a module over the algebra 
$C(X)$ of continuous functions on $X$. Basic bundle theory shows that it is a finitely generated projective module, and the Serre-Swan theorem shows that  the association $V \mapsto  E$  defines   an equivalence between the category  of vector bundles on $X$ on one side and the category of finite projective modules over $C(X)$ on the other side. This shows that any natural  construction on vector bundles can be carried out purely in an algebraic manner using the category of projective modules over the algebra $C(X)$. 
\begin{equation}  \label{swa}\{\text{vector bundles on }X\} \simeq \{ \text{finite projective }C(X)\text{-modules}\}
\end{equation}

\medskip 

Now the point is that we can take any noncommutative algebra $A$ and define  $K_0 (A)$ by simply considering finite projective modules over $A$ up to isomorphism. They form an abelian monoid under the direct sum of modules and we can take the  abelian group that they generate as $K_0(A)$. When $A$ is a topological algebra of a suitable type, like a Banach algebra, we can define $K_1(A)$ as well.  

\medskip

Let us give the description of the finite projective modules over $A_{\theta}$. A general result shows that they are all obtained from the finite projective modules over the smooth algebra $C^\infty(\mathbb T^2_\theta)$. These modules were constructed in Connes's 1980 Comptes Rendus note. They are associated by \eqref{fpmodules} to closed geodesics which are transversals of the Kronecker foliation.  A main result of the 1980 Comptes Rendus note is:

\medskip

 1. The Schwartz space $\mathcal{S}(\mathbb{R})$ is a finite projective module over $C^{\infty}\left(\mathbb{T}_\theta^2\right)$ for the action of the generators $U, V$ on Schwartz functions $\xi(s)$ given by translation of the variable $s \mapsto s-\theta$ and multiplication by $e^{2 \pi i s}$.
 
2. The Murray-von Neumann dimension of $\mathcal{S}(\mathbb{R})$ is $\theta$.

3. The module $\mathcal{S}(\mathbb{R})$ is naturally endowed with a connection of constant curvature, and the product of the constant curvature by the Murray-von Neumann dimension is an integer when the curvature is taken for the derivations $2\pi i\delta_1$ and $2\pi i\delta_2$ and divided by $2\pi i$.

\medskip

It is this surprising integrality of the product of the constant curvature by the (irrational) Murray-von Neumann dimension which was the starting point of noncommutative differential geometry. Using closed geodesic transversals of the Kronecker foliation one obtains the construction of all finite projective modules. 
That these exhaust the modules follows, in particular, from Rieffel's cancellation theorem\footnote{M. Rieffel, The cancellation theorem for projective modules over irrational rotation $C^*$-algebras. Proc. London Math. Soc. 47 (1983), 285-302.} and from the result
 of Pimsner and Voiculescu\footnote{Pimsner, M.; Voiculescu, D. \emph{Exact sequences for $K$-groups and Ext-groups of certain cross-product $C^*$-algebras}. J. Operator Theory 4 (1980), no. 1, 93-118.}  which shows that 
$$K_0 (A_{\theta}) = \mathbb{Z} \oplus \mathbb{Z}, \quad K_1 (A_{\theta})  = \mathbb{Z} \oplus \mathbb{Z}.$$
Using this we  can  define and calculate   the Euler characteristic  of the noncommutative torus as 
$$ \chi(A_{\theta}) =  \text{rank} \, K_0 (A_{\theta})  - \text{rank}\, K_1 (A_{\theta})  =0.$$

We have identified at least one topological invariant, the topological
$K$-theory, which extends relatively easily  to noncommutative algebras and thus to noncommutative topological spaces. With this, we have determined what to put  on the left-hand side of 
\eqref{GB}
 and can now begin to consider  what to do for the right-hand side. 
 \subsection{Cyclic cohomology}
 However, before proceeding, let us take this opportunity to introduce another topological invariant of noncommutative (smooth) spaces: the cyclic (co)homology. This invariant is of utmost importance for noncommutative spaces and noncommutative geometry in general. In fact, cyclic homology is the noncommutative analogue of the de Rham cohomology of differential forms on smooth manifolds, while cyclic cohomology corresponds to the de Rham homology of currents on manifolds.

\medskip 

Cyclic cohomology is a cohomology theory for associative algebras that was introduced by Alain Connes in the early 1980s.\endnote{
    For an in-depth understanding, you can refer to Alain Connes's book \textit{Noncommutative Geometry}.} It plays a crucial role in noncommutative geometry and has deep connections with $K$-theory, algebraic topology, and mathematical physics. Here is a brief description along with some simple examples. 

\medskip 

Let \( A \) be an associative algebra over a field \( k \) of characteristic zero.  The cyclic  cohomology of \( A \),
denoted by \( HC^\bullet(A), \) is  the cohomology of the cyclic complex \( (\text{CC}^\bullet(A), b) \) where $\text{CC}^n(A)$ consists of those $(n+1)$-linear functionals $\varphi$ on $A$ such that 
\[
\varphi(a_0, a_1, \ldots, a_n) = (-1)^n \varphi(a_n, a_0, a_1, \ldots, a_{n-1}), \ \ \forall a_j\in A.
\]
The differential $b$ is defined by 
\[
(b\varphi)(a_0, \ldots, a_{n+1}) = \sum_{i=0}^{n} (-1)^i \varphi(a_0, \ldots, a_i a_{i+1}, \ldots, a_{n+1}) + (-1)^{n+1} \varphi(a_{n+1} a_0, \ldots, a_n).
\]
There is a remarkable operation on cyclic cohomology  implemented by the periodicity operator 
$$ S : HC^n(A) \to HC^{n+2} (A)$$ 
which is reminiscent of Bott periodicity in topological $K$-theory. The most natural way to understand this operation is through quantized calculus, which derives it naturally from the inclusion of Schatten ideals of compact operators. This was the original approach.  Alternatively, and only after the fact, one can use the cup product by the cyclic cohomology of the field $k$, which is a polynomial algebra in a generator of degree $2$, or one can use a bicomplex  description of cyclic cohomology and then the periodicity operator will be simply a shift of degree two in this bicomplex. In any case, we can use $S$ to define the periodic cyclic cohomology groups as direct limits 
$$ HP^{ev} (A) =\varinjlim HC^{2n}(A)$$
 and similarly for the odd periodic groups. 

\medskip 

A crucial property of cyclic cohomology, like $K$-theory,  is its {\it Morita invariance} in the sense that Morita equivalent algebras have isomorphic cyclic cohomologies. In particular for any (unital) algebra $A$, the algebra  \( M_n(A) \) of \( n \times n \) matrices over $A$ has the same  cyclic cohomology groups as $A$.

\medskip 
When we take the two conditions of being cyclic and being a (Hochschild) cocycle for $b$, we say we have a {\it cyclic cocycle}. For $n=0$, a cyclic cocycle is simply a trace on $A$.  In general these two conditions are an avatar of {\it Stokes's formula}  or the fundamental theorem of calculus. To see this let 
 $A=C^{\infty}(M)$ be the algebra of smooth
complex-valued
functions on a closed smooth oriented  manifold $M$ of dimension $n$. We
check that
$$\varphi (f_0, f_1, \dots , f_n): =\int_M f_0df_1 \cdots df_n$$
is a cyclic $n$-cocycle on $A$. The cocycle
property of $\varphi$,
$b \varphi =0$, follows from the Leibniz rule and the trace property of integration.   The  cyclic
property of $\varphi$
$$ \varphi (f_n, f_0, \cdots, f_{n-1})= (-1)^n \varphi (f_0,  \cdots,
f_{n})$$ is more interesting and is related to {\it Stokes's  formula}. In fact since
$$ \int_M ( f_ndf_0 \cdots df_{n-1}-(-1)^n f_0 d f_1 \cdots
df_{n})=\int_M d (f_n f_0df_1 \cdots df_{n-1}),$$
we see that the cyclic property of $\varphi$ follows from Stokes's formula:
$$ \int_M d\omega =0,$$
 valid for any $(n-1)$-form $\omega$ on a closed $n$-manifold  $M$. 

\medskip 

Let $$\Omega_p M: =\text{Hom}_{\text{cont}} (\Omega^p M, \mathbb{C})$$
 denote the continuous dual of the space of smooth $p$-forms on $M$. Elements
of   $\Omega_p M$ are called {\it de Rham $p$-currents} on $M$. A $p$-current $C$ is called {\it closed} if for any $(p-1)$-form
$\omega$ we have $\langle C, \, d\omega\rangle =0$.
It is easy to check that for any $m$-current $C$, closed or not, the cochain
$$\varphi_C (f_0, f_1, \dots , f_m): =\langle C, \,  f_0df_1 \cdots df_m \rangle$$
is a Hochschild cocycle on $ C^{\infty} (M)$. Now  if $C$ is
closed,   then one can easily check that $\varphi_C$ is a cyclic
$m$-cocycle on $C^{\infty} (M)$. We thus obtain  a natural map
$$  Z_m M \to HC^m(C^{\infty} (M)),$$
where $Z_m M \subset \Omega_m M $ is the space of closed $m$-currents on $M$. Now it can be shown that this map in fact induces an isomorphism between the (continuous) periodic cyclic cohomology of the algebra $A = C^{\infty}(M)$ and its de Rham homology of currents
$$ HP^{ev}(A) = \bigoplus_{k} H^{dR}_{2k}(M), \quad \quad   HP^{odd}(A) = \bigoplus_{k} H^{dR}_{2k+1}(M).$$

\medskip 

What is the situation for the noncommutative two-torus? As far as periodic groups go,  it behaves like a manifold (in fact it mimics the two-torus), but the unstable groups can be quite wild and they depend on the Diophantine approximation property of the  deformation parameter  $\theta$. To start, let $\delta_1,
\, \delta_2: \mathcal{A}_{\theta} \to \mathcal{A}_{\theta}$ denote the canonical
derivations of the noncommutative torus and $\varphi_0: \mathcal{A}_{\theta} \to
\mathbb{C}$ its canonical trace. It
can be shown by a direct computation that the $2$-cochain
$\varphi$ defined on $\mathcal{A}_{\theta}$ by
$$ \varphi (a_0, a_1, a_2)=
2 \pi i \varphi_0\, (a_0( \delta_1(a_1)\delta_2(a_2)-\delta_2(a_1)\delta_1(a_2)))$$
is a cyclic 2-cocycle. It is the analogue of the fundamental class of  this noncommutative  manifold. 
In general we have  the following 0-dimensional,
1-dimensional and 2-dimensional cyclic cocycles on
$\mathcal{A}_{\theta}$:
the trace $\varphi_0$, and
\begin{eqnarray*}
\varphi_1(a_0, a_1)&=& \varphi_0(a_0 \delta_1 (a_1)), \quad \varphi'_1 (a_0,
a_1)=\varphi_0 (a_0 \delta_2(a_1)),\\
\varphi_2(a_0, a_1,
a_2)&=&\varphi_0 (a_0( \delta_1(a_1)\delta_2(a_2)-\delta_2(a_1)\delta_1(a_2))).
\end{eqnarray*}

It  is shown\footnote{A. Connes, Non-commutative differential geometry. Inst. Hautes Études Sci. Publ. Math. No. 62 (1985), 41-144.} that these classes form a basis for
the continuous periodic cyclic cohomology of $\mathcal{A}_{\theta}$. From  this it follows that 
$HP^{ev}(\mathcal{A}_{\theta}) = \mathbb{C}^2$  and 
$HP^{odd}(\mathcal{A}_{\theta}) = \mathbb{C}^2.$  Thus we have yet another reason to think that the Euler characteristic of $\mathcal{A}_{\theta}$, now defined as 
$$\chi ( \mathcal{A}_{\theta}) = \text{dim} \,HP^{ev}(\mathcal{A}_{\theta}) - \text{dim} \, HP^{odd}(\mathcal{A}_{\theta}),$$ 
is $0$. 
\begin{remark*} Exotic smooth structures.
Consider the case where the deformation parameter $\theta$ is a \emph{Liouville number} (i.e., it does not satisfy a Diophantine condition). In this delicate analytical setting, the ``small divisors'' problem implies that the Hochschild cohomology groups $H^1$ and $H^2$ become infinite-dimensional and non-Hausdorff (while the periodic groups are both equal to $\C^2$).

\medskip 

This surprising behavior at the infinitesimal level is reminiscent of the deep results by Michael Herman on the  existence, when $\theta$ is a  Liouville number,  of a diffeomorphism $\phi$ of the circle with rotation number $\theta$ such that the associated mapping torus carries a foliation whose von Neumann algebra is of type III. This stands in sharp contrast to the standard rotation, which yields a hyperfinite type II factor.

\medskip

Moreover, a classical result of Denjoy ensures that, at the topological level, any $C^2$-diffeomorphism with irrational rotation number $\theta$ is topologically conjugate to the rigid rotation $R_\theta$. Consequently, the crossed product $C^*$-algebra $C(S^1) \rtimes_\phi \Z$ is isomorphic to the standard noncommutative torus $C(\mathbb T^2_\theta)$.

\medskip

We are thus presented with a remarkable phenomenon: two noncommutative spaces that are isomorphic as $C^*$-algebras (topologically identical) but distinct as von Neumann algebras (measure-theoretically distinct). This suggests the existence of an \emph{exotic smooth structure} on the noncommutative torus $\mathbb T^2_\theta$. 
While the ``topology'' is fixed by $\theta$, the differential structure can vary wildly. The analysis of the smooth structures on $\mathbb T^2_\theta$  in the opposite case of  numbers $\theta$  where Herman's smooth conjugacy theorem  applies remains a challenging open question.
\end{remark*}

\medskip 
For our last example let us show how group cohomology is related to cyclic cohomology. 
Let $\Gamma$ be a discrete group. One of the most important noncommutative spaces is the dual of $\Gamma$, whose points can be thought of as irreducible unitary representations. It is encoded by the {\it group ring}  $A= \mathbb{C} \Gamma$ and its various completions to a topological algebra like a Banach algebra, a $C^*$-algebra, or a von Neumann algebra.

\medskip 

An early success of the theory was  the result of  Connes\footnote{A. Connes, Non-commutative differential geometry. Inst. Hautes Études Sci. Publ. Math. No. 62 (1985), 41-144.} showing in the early 1980s that the cyclic cohomology group
$HC^n (\mathbb{C}\Gamma)$  contains the group cohomology $H^n(\Gamma, \mathbb{C})$ as a
summand.  In
this way we  obtain  a map from the group cohomology of $\Gamma$ to the cyclic cohomology of $\mathbb{C} \Gamma$,
$$H^n(\Gamma, \mathbb{C}) \longrightarrow HC^n( \mathbb{C} \Gamma), \quad c\mapsto \varphi_c.$$ A complete determination of  $HC^n (\mathbb{C}\Gamma)$ was then obtained by Dan Burghelea, who showed that it decomposes over the conjugacy classes of $\Gamma$ and related it to $S^1$-equivariant cohomology of the free loop space  of the classifying space $B\Gamma$\footnote{D. Burghelea, The cyclic homology of the group rings. Comment. Math. Helv. 60 (1985), 354-365.}.

\medskip 

The key difficulty is to extend the cyclic cocycles $\varphi_c$ associated to group cocycles $c$ from the group ring $\C\Gamma$ to a smooth subalgebra of the  reduced $C^*$-algebra $C^*_r(\Gamma)$ with the same $K$-theory as $C^*_r(\Gamma)$. A major case in which this was done is when $\Gamma$ is  a  hyperbolic group, and this led to the proof of the Novikov higher signature conjecture for these groups in the joint paper of Connes and H. Moscovici\footnote{\emph{Cyclic cohomology, the Novikov conjecture and hyperbolic groups}. Topology 29 (1990), no. 3, 345-388.}.

\medskip

\subsection{Scalar curvature}
Now that we have some  understanding of what we should put on the left-hand side of the  putative Gauss-Bonnet theorem \eqref{GB} for the noncommutative torus, let us think about its right-hand side. The main question is how to define the {\it scalar curvature} of a noncommutative space, in terms of  its line element, or metric,  given in  the form of a Dirac operator. Here   the main ideas come from spectral geometry  and the asymptotic expansion of the heat kernel for a smooth manifold, which we shall briefly recall now. 

\medskip 
A   core result  of spectral geometry,
  Gilkey's theorem,   gives the most precise information on the asymptotic expansion of heat kernels for a large class of elliptic partial differential operators. This result and its noncommutative analogue  play  an important role in defining and computing curvature invariants in noncommutative geometry.  Let $M$ be a smooth closed manifold with 
  a Riemannian metric $g$  and a vector bundle $V$ on $M$.  An operator
   $P: \Gamma (M, V) \to \Gamma (M, V)$ on smooth sections of $V$  is called a  Laplace-type operator if in local coordinates it  looks like
$$ P= -g^{ij}\partial_i \partial_j + \text{lower orders}.$$
Examples of Laplace-type operators include the Laplacian on forms
$$\Delta =(d+ d^*)^2: \Omega^p(M) \to \Omega^p(M),$$ and the Dirac Laplacians $\Delta= D^* D$, where 
$ D: \Gamma (M, S) \to \Gamma (M, S)$
is a generalized Dirac operator. 

Now if 
 $P$ is a Laplace-type operator, 
then there exists a unique connection $\nabla$ on the vector bundle $V$ and an endomorphism $E\in {\rm End}(V)$ such that   
\begin{equation*}\label{decomposition}
P = \nabla^*\nabla - E.
\end{equation*}  
Here $\nabla^*\nabla$ is the connection Laplacian,  which is locally given by $-g^{ij}\nabla_{i}\nabla_{j}$.
For example, the Lichnerowicz formula for the Dirac operator,  $D^2 =\nabla^*\nabla-\frac{1}{4}R$ (in the sign convention for $R$ explained below),  gives 
\[
E=\frac{1}{4} R,
\] 
where $R$ is the scalar curvature. 
Now $e^{-tP}$ is a smoothing operator with a smooth kernel $k(t, x, y).$ 
 There is an asymptotic expansion near $t=0$ 
$$\tr\, k(t, x, x) \sim \frac{1}{(4 \pi t)^{m/2}}  (a_0 (x, P) + a_2 (x, P)t + a_4 (x, P)t^2 + \cdots), $$
where  $a_{2k} (x, P) $ are known as the  DeWitt-Gilkey-Seeley coefficients. Here $m$ is the dimension of the manifold. Gilkey's theorem asserts that 
$a_{2k}(x, P)$ can be expressed in terms of universal polynomials in the Riemann curvature tensor of $g$, the curvature of $\nabla$, the endomorphism $E$, and their covariant derivatives. 
Gilkey has computed the first  three  nonzero  terms and they are:
\begin{eqnarray*}
a_0 (x,P)&=& \tr(1),\\
a_2(x,P)&=&  \tr\big (E-\frac{1}{6}R \big ), \nonumber\\
a_4(x,P) &=& \frac{1}{360} 
\tr \Big ( \big(-12 R_{;kk} + 5 R^2  - 2 R_{jk} R_{jk} +2 R_{ijkl} R_{ijkl}\big) \nonumber  \\
&&\qquad\qquad  - 60 R E+ 180 E^2+ 60 E_{;kk} + 30 \Omega_{ij} \Omega_{ij}\Big ). 
\end{eqnarray*}

 Here $R$ is the scalar curvature acting as a scalar operator, $R_{ij}$ is the Ricci tensor and $R_{ijkl} $ is the curvature tensor. Also the $\Omega_{ij}$ are the components of the curvature of the connection $\nabla$, $\Omega=\frac{1}{2}\Omega_{ij}\,dx^i\wedge dx^j$. These are Gilkey's formulas, written with the sign convention in which the scalar curvature $R$ is negative on round spheres. This is the opposite of the convention of Chapters \ref{Ode} and \ref{GeomSpec}, where the Lichnerowicz formula reads $D^2=\nabla^*\nabla+\frac{\kappa}{4}$ and the second heat coefficient of the scalar Laplacian is $\frac{1}{6}S$; Chapter \ref{GeomSpec} also numbers the heat coefficients by the power of $t$, so that its $a_1$ is the $a_2$ of this section. The first two  terms in the above list   allow us to  define   the scalar and Ricci curvatures in terms of heat kernel coefficients and extend them to noncommutative settings.  

\medskip 

Alternatively,  one can use  spectral zeta functions to extract information from the spectrum. The reason is that the heat trace and spectral zeta function  are 
related via  the Mellin transform. 
For a  concrete example, let $\triangle$  denote  the Laplacian on functions on an $m$-dimensional closed Riemannian manifold. Define
$$ \zeta_{\triangle} (s) = \sum \lambda_i^{-s}   \quad \quad \text{Re}(s) >\frac{m}{2},$$ 
where the sum is over non-zero (positive) eigenvalues. 
The spectral invariants $a_{2j}$ in the heat trace asymptotic expansion
$$ \text{Trace} (e^{-t \triangle}) \sim
  (4 \pi t)^{\frac{-m}{2}} \sum_{j=0}^\infty a_{2j} t^j \quad \qquad  \quad (t \to 0^+)
$$
are related to residues of the spectral zeta function by 
$$  \text{Res}_{s=  \alpha}\zeta_{\triangle} (s)=  (4 \pi )^{-\frac{m}{2}}\frac{ a_{m-2\alpha}}{\Gamma (\alpha)}, \quad \quad   \alpha = \frac{m}{2}-j>0.$$
To get to the local invariants like scalar curvature,  we can consider {\it localized zeta functions}. 
 Let 
$$\zeta_f (s):= \text{Tr}\, (f\triangle^{-s}),  \, \,  f \in C^{\infty}(M).$$
 Then we have
$$\text{Res}\, \zeta_f (s)|_{s= \frac{m}{2}-1}= -\frac{(4 \pi)^{-m/2}}{6\,\Gamma (m/2-1)}\int_M f (x) R  (x) d\text{vol}_x,  \quad m \geq 3,$$
$$\zeta_f (s)|_{s=0} =  -\frac{1}{24\pi}\int_M f (x) R  (x) d\text{vol}_x    - \text{Tr} (f P),   \quad \quad   m=2,$$
where $P$ is the projection onto zero eigenmodes of $\triangle$. Thus the scalar curvature $R$ appears as the density function for the  localized spectral zeta function.  The above two formulas allow us to define the scalar curvature of spectral  shapes with integral spectral dimension. 

\medskip 

Let us now go back to the case at hand, the noncommutative two-torus.  We saw that after fixing a  complex number $\tau$ in the upper half-plane  to define 
 a complex structure and  hence  a conformal structure, we can 
 conformally perturb  the flat metric  by a fixed conformal 
factor $e^{-h}$, $h=h^* \in \mathcal{A}_{\theta}$. The Laplacian of this  curved metric  can be shown to be   anti-unitarily equivalent to the operator 
\[
\triangle_{\tau, h} = e^{h/2} \triangle_{\tau, 0} \,e^{h/2},  
\]
where 
\[
\triangle_{\tau, 0} = \delta_1^2 + 2 \tau_1 \delta_1 \delta_2 + |\tau|^2 \delta_2^2
\]
is the Laplacian of the flat metric in the conformal class determined by 
$\tau=\tau_1 + i \tau_2$.   
The pseudo\-differential symbol of $\triangle_{\tau, h} $ is the sum of the following 
homogeneous components of order 2, 1 and 0, in which we use $k=e^{h/2}$ for simplicity:  
\begin{eqnarray*}  
p_2(\xi)&=& \xi_1^2k^2+|\tau|^2\xi_2^2k^2+2\tau_1\xi_1\xi_2k^2, \\ 
p_1(\xi)&=&2\xi_1k\delta_1(k) + 2|\tau|^2\xi_2k\delta_2(k) +
2\tau_1\xi_1k\delta_2(k)+2\tau_1\xi_2k\delta_1(k),\\
p_0(\xi)&=& k\delta_1^2(k)+ |\tau|^2k\delta_2^2(k) + 2\tau_1k\delta_1\delta_2(k).
\end{eqnarray*}

The analogue of the scalar curvature is then the term $a_2(\triangle_{\tau, h}) \in \mathcal{A}_{\theta}$ 
appearing in the small-time ($t \to 0^+$) asymptotic expansion
\begin{equation}
\label{heatexpnc2ttauh}
\Tr(a e^{-t \triangle_{\tau, h}}) 
\sim 
t^{-1} \sum_{n=0}^\infty \varphi_0 \left (a \, a_{2n}(\triangle_{\tau, h}) \right ) \, t^n, 
\qquad a \in \mathcal{A}_{\theta}, 
\end{equation}
where $\varphi_0$   is the standard trace on $\mathcal{A}_{\theta}$.

This is as far as the definitions go. But computing an explicit formula for the scalar curvature was  a difficult  task that  was eventually  done by two teams independently and at the same time.\endnote{The relevant references are:\par
1) A. Connes and H. Moscovici. {\it Modular curvature for noncommutative two-tori.} J. Amer. Math.
Soc., 27(3):639–684, 2014.

 2) F. Fathizadeh and M. Khalkhali. {\it Scalar curvature  for the noncommutative two torus.} J. Noncommut. Geom., 7(4):1145–1183, 2013. 

See also: F. Fathizadeh and M. Khalkhali (2019), 
{\it Curvature in Noncommutative Geometry,} in Advances in Noncommutative Geometry, pp. 321-420.
This paper offers a comprehensive overview of modern approaches to curvature in noncommutative geometry, detailing developments such as the noncommutative Gauss-Bonnet theorem and curvature calculations via heat kernel asymptotics for curved noncommutative tori. The Gauss-Bonnet theorem for curved noncommutative tori is due to A. Connes and P. Tretkoff for $\tau=i$, and to F. Fathizadeh and M. Khalkhali for general $\tau$.} Here is the final result:

\medskip 

{\bf Theorem.}
{\it The scalar curvature $a_2(\triangle_{\tau, h}) \in \mathcal{A}_{\theta}$ of a general metric 
in the conformal class associated with a complex number $\tau = \tau_1 + i \tau_2$ 
in the upper half-plane is given by 
\begin{eqnarray}\label{localexp}
&&a_2(\triangle_{\tau, h}) 
=-\frac{\pi}{\tau_2}\Big(K(\nabla) \big (\delta_1^2(\tfrac{h}{2}) + |\tau|^2 \delta_2^2(\tfrac{h}{2}) +2 \tau_1 \delta_1\delta_2(\tfrac{h}{2}) \big )  \nonumber \\
&& \, \, +  H(\nabla_1, \nabla_2) \big ( \delta_1(\tfrac{h}{2}) \delta_1(\tfrac{h}{2}) + |\tau|^2 \delta_2(\tfrac{h}{2}) \delta_2(\tfrac{h}{2}) +  \tau_1 \delta_1(\tfrac{h}{2}) \delta_2(\tfrac{h}{2}) + \tau_1 \delta_2(\tfrac{h}{2}) \delta_1(\tfrac{h}{2}) \big)\Big). \nonumber 
\end{eqnarray}}

\medskip

Let us briefly explain this formula. First of all,  the functions $K$ and $H$ are analytic functions given by explicit formulas
\begin{equation*} \label{1varsc2}
K(x) = \frac{2 e^{x/2} (2 + e^x (-2 + x) + x)}{(-1 + e^x)^2 x} ,
\end{equation*}
and
\begin{multline*} \label{H}
H(s, t) = \\
-\frac{-t (s + t) \cosh{s} +  s (s + t) \cosh{t} - (s - t) (s + t + \sinh{s} + \sinh{t} - \sinh(s + t))}{s t (s + t)\sinh(s/2) \sinh(t/2) \sinh^2 ((s + t)/2) },
\end{multline*}
and $\nabla$ 
is the logarithm of the modular automorphism $\Delta(a) = e^{-h} a e^{h}.$ Hence it  is the derivation given by taking  the 
commutator with $-h$. In $H(\nabla_1, \nabla_2)$, the first variable $\nabla_1$ is $\nabla$ acting on the left factor of each product, and the second variable $\nabla_2$ is $\nabla$ acting on its right factor.

\begin{figure}[H]
\begin{center}
\includegraphics[scale=0.6]{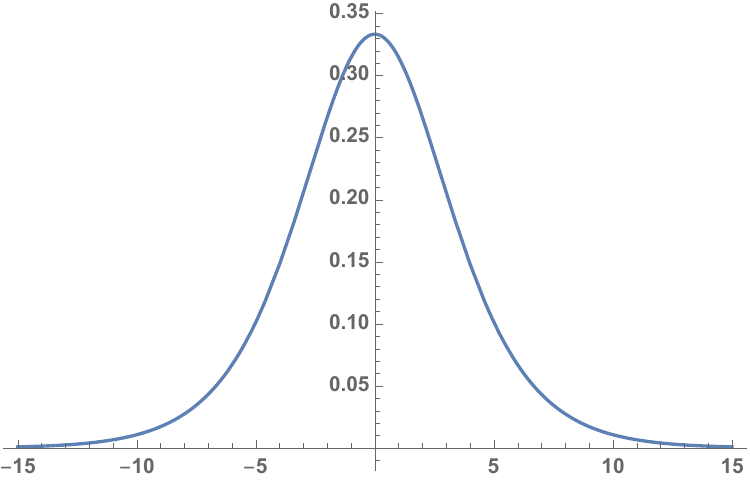}
\caption{Graph of $K$.}
\end{center}
\label{Kfor2torus}
\end{figure}

\begin{figure}[H]
\begin{center}
\includegraphics[scale=0.6]{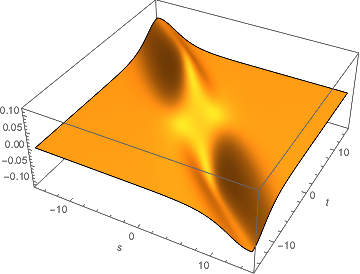}
\caption{Graph of $H$. }
\end{center}
\label{Hfor2torus}
\end{figure}

 Now  we can state the  Gauss-Bonnet theorem for $A_{\theta}$   as follows. 

\medskip 

{\bf Theorem (Gauss-Bonnet  for curved   noncommutative  tori).}
{\it For any choice of the complex number $\tau$ in the upper half-plane and 
any conformal factor $e^{-h}$, where $h=h^* \in \mathcal{A}_{\theta}$, one has 
\[
\varphi_0(a_2(\triangle_{\tau, h})) = 0. 
\]
Hence the total curvature of $A_{\theta} $ is independent of $\tau$ and $h$ defining the metric. }

  \section{The smooth level}
\label{GVCyclic}
     
        In the previous section, we observed how cyclic homology emerges as the natural replacement for de Rham cohomology in defining topological invariants for noncommutative spaces. It is important to emphasize the role of \textit{smoothness} here. Just as classical de Rham theory relies on differential forms and is tailored for smooth manifolds, cyclic homology finds its greatest power in the presence of smooth algebras. 
We close this chapter by highlighting the deep interplay  between the Godbillon-Vey invariant of a codimension-one foliation and the flow of weights of the associated von Neumann algebra. This relationship bridges differential topology and operator algebras, revealing deep insights into the structure of foliated manifolds thanks to techniques of noncommutative geometry.

\medskip 

Let \( \mathcal{F} \) be a smooth, transversely oriented codimension-one foliation on a compact manifold \( M \). Let   \( \mathcal{M} \) be the von Neumann algebra associated  to \( \mathcal{F} \); its fundamental invariant is given by the \emph{flow of weights} $(\mathrm{Mod}(\mathcal{M}),\theta_\lambda)$, $\lambda\in \R_+^*$, introduced in the paper by Connes and 
Takesaki\footnote{The flow of weights on factors of type III. Tohoku Math. J. (2) 29 (1977), no. 4, 473-575.}. Roughly speaking, this flow is a synthesis of the invariant defined in Connes's thesis and the dual action construction of Takesaki; it is defined as the  dual action of the group $\R_+^*$, restricted to the center of the crossed product algebra of $\mathcal M$ by its modular automorphism group.

\begin{theorem*}\footnote{For full details see A. Connes, \textit{Noncommutative Geometry}, Academic Press, 1994, III, 6 $\gamma$ and references therein.}
If the Godbillon-Vey class  $GV \in H^3 (M,\R )$ is nonzero,  there
exists a $\theta_\lambda$-invariant probability measure in the normal
measure class on $\mathrm{Mod}(\mathcal{M})$.
\end{theorem*}
Since the flow of weights of semifinite (type I or II) von Neumann algebras does not admit  a $\theta_\lambda$-invariant probability measure in the normal
measure class, it follows that if the Godbillon-Vey class $GV \in H^3 (M,\R )$
is not zero,  $\mathcal{M}$ has a non-trivial type III component. This consequence is due to S. Hurder\footnote{S. Hurder and A. Katok, Secondary classes and transverse measure theory of a foliation. Bull. Amer. Math. Soc. (N.S.) 11 (1984), 347-350.}. 

Technically, this result is achieved by pairing a specific cyclic 2-cocycle with $K$-theory. This cocycle, denoted $I_D\dot{\tau}$, is constructed as the contraction of the time derivative $\dot{\tau}$ of the transverse fundamental class $\tau$ with the generator $D$ of the time evolution. 
The remarkable properties of this cyclic cocycle allow one to rigorously define an invariant functional. To establish its non-triviality, one employs the \emph{assembly map}, the fundamental machine for constructing $K$-theory classes for the $C^*$-algebra of a foliation. 
This construction, which lies at the very root of the Baum-Connes conjecture, will be the subject of the next chapter.

 \newpage
\theendnotes
\setcounter{endnote}{0}

\chapter{Noncommutative tools}

\label{NCtools}
In this chapter we  explain one of the cornerstones of noncommutative geometry, the {\it Baum-Connes  conjecture},  which influenced the development of the subject and its applications to topology and analysis in a major way. 
As we shall  explain, it turns out that the type of construction described in the last chapter, of associating a finite projective module with a transversal for a foliation, is, in fact, the root of the conjecture.

The turning point happened in 1980, at  a conference in Kingston, Ontario, Canada, 
which was the meeting point of quite different groups.
One of these groups was associated with the BDF theory of Brown, Douglas, and Fillmore, which is  a theory of $K$-homology constructed from purely operator-theoretic motivations as extensions of $C^*$-algebras.\endnote{% 
The \textit{Brown-Douglas-Fillmore (BDF) theory} provides a deep link between \textit{$K$-homology}, the dual of topological  \textit{$K$-theory}, and \textit{extensions of $C^*$-algebras}. In particular, BDF theory characterizes the \textit{$K$-homology} of a compact space \( X \) in terms of \textit{extensions} of the $C^*$-algebra \( C(X) \) by the algebra of compact operators \( \mathcal{K} \).
Let \( X \) be a compact metrizable space. The odd {\it $K$-homology} of \( X \), denoted \( K_1(X) \), can be interpreted as the classification of certain kinds of extensions of the $C^*$-algebra \( C(X) \) of continuous functions on \( X \) by the $C^*$-algebra \( \mathcal{K} \) of compact operators on a separable Hilbert space.
An \textit{extension} of \( C(X) \) by \( \mathcal{K} \) is an exact sequence of $C^*$-algebras:
\[
0 \to \mathcal{K} \to E \to C(X) \to 0,
\]
where \( E \) is a $C^*$-algebra that contains \( \mathcal{K} \) as an ideal, and the quotient \( E/\mathcal{K} \) is isomorphic to \( C(X) \).
Such an extension corresponds to a class in the \textit{Brown-Douglas-Fillmore} extension group \( \text{Ext}(C(X), \mathcal{K}) \), which is isomorphic to \textit{$K$-homology} \( K_1(X) \).}
Another key element was the observation, a fundamental one indeed, by Michael Atiyah, that in ordinary topology, the theory which is dual to $K$-theory, and is called $K$-homology,  is best understood in terms of Hilbert space representations and abstract elliptic operators\endnote{%
Atiyah's approach to \textit{$K$-homology} (M. F. Atiyah, ``Global theory of elliptic operators,” Proceedings of the International Conference on Functional Analysis and Related Topics (University of Tokyo Press, Tokyo, Japan, 1970)) uses the notion of \textit{abstract elliptic operators} to provide a dual picture to \textit{$K$-theory}. In $K$-theory, vector bundles over a topological space are classified, while $K$-homology classifies geometric cycles associated with elliptic operators. Atiyah's insight was to construct $K$-homology classes using \textit{elliptic operators} on smooth manifolds as a guide. 
Let \( X \) be a smooth compact manifold. A differential operator \( D \) on \( X \) is called elliptic if its \textit{symbol} \( \sigma(D) \) is invertible away from the zero section of the cotangent bundle.
Consider a differential operator \( D \) of order \( m \):
\[
D: C^\infty(X, E) \to C^\infty(X, E'),
\]
where \( E \) and \( E' \) are smooth vector bundles over \( X \). The operator \( D \) is elliptic if its \textit{principal symbol} \( \sigma_m(D) \) 
\[
\sigma_m(D)(x, \xi): E_x \to E'_x 
\]
is invertible for all nonzero covectors \( \xi \in T^*X \). 
Atiyah’s \textit{abstract elliptic operators} extend the notion of $K$-homology beyond smooth manifolds to more general spaces. An abstract elliptic operator consists of:
\begin{itemize}
    \item A $\mathbb{Z}_2$-graded Hilbert space \( \cH \) on which the $C^*$-algebra \( A=C(X) \) of continuous functions on a compact space \( X \) acts by bounded (even) operators,
    \item An odd  Fredholm operator \( F \) such that \( [F, a] \)  and $F^2-I$ are  compact for all \( a \in A \).
\end{itemize}
This data defines a \textit{$K$-homology class} for the space \( X \), generalizing the notion of elliptic operator.
Given an elliptic operator \( D \), Atiyah shows that this operator defines a class in \textit{$K$-homology} \( K_*(X) \). In fact, for an elliptic operator \( D \), the Fredholm operator it induces between appropriate Sobolev spaces defines a $K$-homology class. This class is independent of the specific choice of \( D \) within its homotopy class.}.
That was an absolutely crucial point, which was a byproduct of the index theorem of Atiyah and Singer, and which played a key role as  another pillar of noncommutative geometry  in the following years.

\medskip 

But in fact, at the Kingston conference, Paul Baum was describing  $K$-homology as a purely  geometric theory, by means of what Paul Baum and Ron Douglas designated at that time as a triple $(M, E, f)$.
In other words, they were proposing a description of $K$-homology cycles in geometric terms, where a $K$-homology cycle is described by a compact spin$^c$ manifold $M$, endowed with a complex vector bundle $E$, and with a map $f$ from this manifold to the space $X$ whose $K$-homology one wants to understand.

Their theory displayed the fact that one could construct $K$-homology cycles by mapping manifolds to the space $X$, and this then clicked with the construction of $K$-theory classes from transversals. Indeed, a transversal to a foliation is not a map from the leaf space of the foliation to another space; rather, such a transversal is a very special case of a map from another manifold to the quotient space. 
Such maps are easy to obtain using the homotopy quotient, and that was  the origin of a general construction of $K$-theory classes underlying the conjecture, which we shall discuss in Section \ref{bcdream}.

The operator-theoretic incarnation of $K$-homology classes, central to Atiyah's global theory of elliptic operators, serves as the foundation for a rich array of noncommutative analogues to classical differential-topological tools. 
Built upon the machinery of cyclic cohomology and $K$-theory, these constructions allow us to reconstruct familiar invariants, such as de Rham cohomology and the Chern-Weil theory of characteristic classes, within the noncommutative realm.

However, this extension is not merely a formal generalization. The essence of the quantum 
theory is \emph{integrality},  a feature that imposes a discrete structure absent in the classical continuum. 
This fundamental discreteness necessitates a departure from standard infinitesimals, giving rise to an  entirely new conceptual framework: the \emph{quantized calculus}. We shall dedicate the last part of this chapter to the description of this calculus.

\section{I have a dream}\label{bcdream}

\begin{quote}
{\it  ``In the broad light of day mathematicians check their equations and their proofs, leaving no stone unturned in their search for rigour. But, at night, under the full moon, they dream, they float among the stars and wonder at the miracle of the heavens. They are inspired. Without dreams there is no art, no mathematics, no life."}\\
--- Sir Michael Atiyah 
\end{quote}

Conjectures are  dreams of mathematicians and,  as such,  play a major role in the advancement of mathematics, serving as both the seeds of discovery and the milestones of intellectual progress.
Like dreams in other creative fields, they are a mixture of intuition, insight, and imagination that points towards uncharted territories.
Unlike established theorems, conjectures stand at the edge of the known, inviting mathematicians to explore the unknown.
They embody the spirit of curiosity, sparking dialogue, debate, and rigorous investigation.
Many of the greatest leaps in mathematics, from Fermat's last theorem to the Poincar\'e conjecture, originated as conjectures that galvanized entire generations of mathematicians.
Conjectures provide direction to the field, uniting mathematicians in their pursuit of truth and shaping the evolution of mathematical thought.

\medskip 

In many ways, conjectures in mathematics resemble dreams in art, literature, or science.
Just as an artist might dream of capturing an ineffable emotion or a scientist might envision a groundbreaking theory, mathematicians craft conjectures as imaginative glimpses of deeper truths.
They are not mere guesses but are often grounded in calculations, patterns, and insights that hint at profound structures.
Yet, like dreams, conjectures are not fully formed; to be elevated to established knowledge, they require rigorous proof.
This dynamic interplay between the boldness of conjectures and the rigidity of proofs is at the heart of mathematical creativity.
In this sense, conjectures not only push the boundaries of knowledge but also reflect the shared human aspiration to make sense of the universe's mysteries, whether through numbers, shapes, or ideas.

\medskip 

When a conjecture encompasses a vast array of cases, it may well be that the simple dichotomy ``true or false'' is no longer the most appropriate framework.
In such instances, a counterexample often allows one to better understand the roots of the proofs for the valid cases.
As we shall see, the domain of validity of the Baum-Connes conjecture has been remarkably extended by the work of many mathematicians.
One of the most stunning results is Vincent Lafforgue's proof of the validity of the conjecture with coefficients for hyperbolic groups.

\medskip

In the framework of the conjecture, the assembly map establishes a bridge between two worlds of fundamentally different natures, and this connection yields new insights on both sides.
The geometric or topological side deals with ordinary spaces, generally considered up to homotopy.
It belongs to the realm of standard mathematical constructs where the computational tools are well established, even if explicit computations can reveal significant difficulties.
The ingredients here involve classical cohomology theories, characteristic classes, and classifying spaces such as Borel homotopy quotients; notably, there is no incursion of noncommutative geometry into this territory.
The analytic side, by contrast, is situated purely within the territory of noncommutative geometry.
It involves deep properties of the $C^*$-algebra encoding ``delicate'' quotients, which, in the simplest instances, are the ergodic quotients of an ordinary topological space by the action of a discrete group, or the leaf space of a foliation.
Noncommutative invariants, such as the $K$-theory of the $C^*$-algebra, encode global properties like the higher signatures involved in the Novikov conjecture or the vanishing phenomena due to positive scalar curvature.
These types of global results can only be reached at the $C^*$-level due to the existence of a global, noncommutative algebra that encodes the whole geometry in one stroke, unlike what is achieved by local considerations.
The power of the global representation of the geometry at the $C^*$-level lies in Hilbert space operator techniques, such as the holomorphic spectral calculus, as well as in the key role of positivity.

\medskip

The relationship between these two distinct worlds---the classical realm of homotopy theory and the noncommutative landscape---is established by the assembly map.
We shall now motivate this map at a conceptual level.
Its origins can be traced to the Atiyah-Singer index theorem, specifically to one of the early proofs modeled on the Grothendieck-Riemann-Roch theorem.
The key ingredient is ``wrong-way functoriality'' (or the pushforward) in $K$-theory.
Given a morphism $f:X\to Y$ of spaces, this wrong-way functoriality allows one to map the $K$-theory of $X$ to the $K$-theory of $Y$, proceeding in the opposite direction to the usual canonical pullback of vector bundles.
The existence of this map requires an additional datum: a $K$-orientation of $f$. We shall simply note here that this orientation is what enables the use of Poincar\'e duality.
Crucially, when this wrong-way functoriality is applied to the map $f:V\to *$, from a manifold to a single point, it coincides with the Atiyah-Singer index map.
Moreover, when $f$ is an embedding, the wrong-way map admits a very simple geometric interpretation involving the extension of a vector bundle to a tubular neighborhood of the range of $f$.
Once the functoriality of this construction $f_!:K(X)\to K(Y)$ is established, the proof of the Atiyah-Singer index theorem is reduced to Bott periodicity by factoring the map $f:V\to *$ through an embedding of $V$ into $\R^n$.

\begin{figure}[H]
\begin{center}
\includegraphics[scale=0.45]{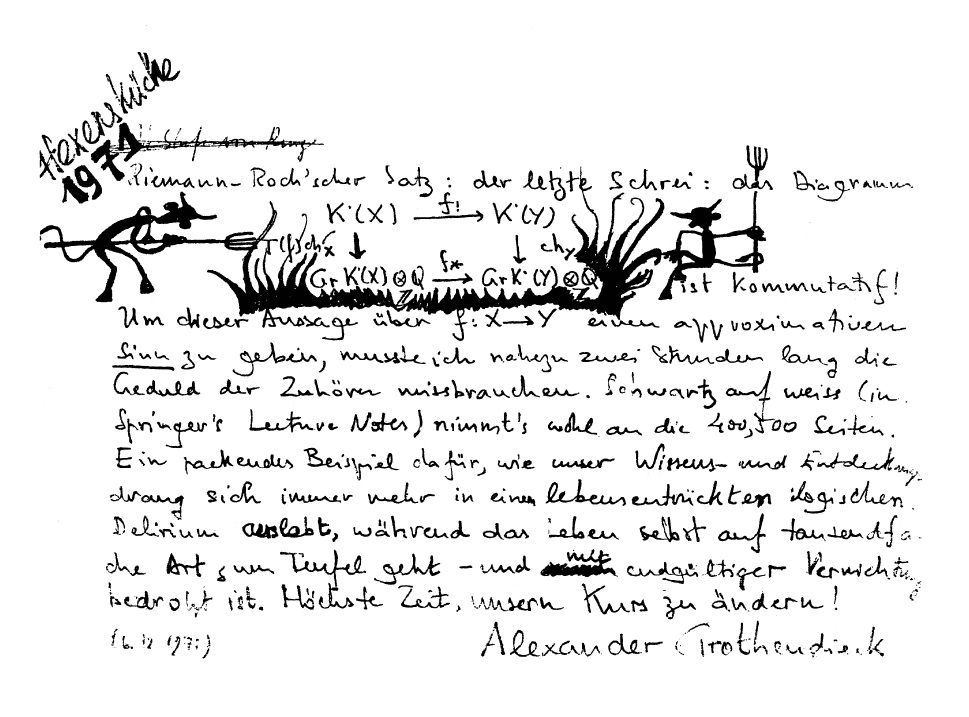}
\caption{Drawing by Grothendieck of his Riemann-Roch theorem in a fire tended  by devils. The German text under the drawing is very instructive.  }
\label{tree}
\end{center}
\end{figure}

In the case of foliations, the first step was the longitudinal index theorem  for measured foliations: A. Connes, 
Sur la théorie non commutative de l'intégration. (French) Algèbres d'opérateurs (Sém., Les Plans-sur-Bex, 1978), pp. 19-143, Lecture Notes in Math., 725, Springer, Berlin, 1979. The review of this paper by Michael  Atiyah is as follows:
\begin{quote}
{\it ``This is a very substantial paper whose range of contents is inadequately described by its rather neutral title. In part the main result which provides much of the motivation is an extension of the Atiyah-Singer index theorem to the case of a compact foliated manifold $M$. This extension considers an elliptic differential operator $D_L$ along the leaves $L$ of the foliation and is concerned with the square-integrable solutions of $D_L=0$ and the adjoint equation $D_L^*=0$. To formulate an index theorem one has first of all to make sense of the notion of the index of $D_L$ `averaged' over all leaves $L$. There are two difficulties to be overcome: the solution space of each $D_L$ may be infinite dimensional, and the space of all $L$ is usually very singular measure-theoretically so that `averages' cannot be defined in the standard way. The author shows how to overcome both these difficulties by a fundamental generalization of the notion of measurable function on such spaces. This generalization has other natural applications in geometry and is treated in considerable detail quite independently of the index problem described above.
Another essential ingredient in the author's theory is that of a transverse measure. For a foliation this was used by Ruelle and Sullivan to define the fundamental class $e \in H_p(M, \R)$ where $p$ is the dimension of the leaves. In the index formula this fundamental class plays the usual role of the fundamental (top-dimensional) class of a manifold. The transverse measure also defines the trace for a von Neumann algebra associated to the foliation, and the averaged index mentioned earlier can also be viewed in terms of von Neumann dimensions. Thus the author's index theorem fits into the general programme outlined by I. M. Singer [Prospects in mathematics (Proc. Sympos., Princeton Univ., Princeton, N.J., 1970), pp. 171-185, Ann. of Math. Studies, No. 70, Princeton Univ. Press, Princeton, N.J., 1971; MR0343319].
The main technical tool introduced is that of a groupoid with transverse measure. In fact the theory of these objects occupies much of the paper and, as the author shows, it is intimately related to the theory of von Neumann algebras and in particular to the theory of traces and weights. One important point is that such groupoids have good functorial properties, a fact which justifies their introduction and is a major advantage over other technical approaches. A foliation with transverse measure gives rise to a groupoid by a simple holonomy construction due to Winkelnkemper.

\medskip 

The fusion of geometry and functional analysis in this paper is very deep and is likely to have a significant influence on future developments."}
\end{quote}
The next step  was to get rid of the role of a transverse measure and formulate the longitudinal index formula at the level of the $K$-theory of the $C^*$-algebra of the foliation. There, a key tool entered the scene: the Kasparov bivariant $K$-theory. In the paper
 of Connes and Skandalis, ``The longitudinal index theorem for foliations,'' Publ. Res. Inst. Math. Sci. 20 (1984), no. 6, 1139-1183, the index theorems are deduced  from the construction of a canonical bivariant $K$-theory class $f!$  given a $K$-oriented map $f$ of foliated manifolds. The  crucial point is to show that these constructions are functorial\endnote{M.~Hilsum and G.~Skandalis, {\em Morphismes $K$-orientés d'espaces de feuilles et fonctorialité en théorie de Kasparov (d'après une conjecture d'A.~Connes)}, Ann. Sci. École Norm. Sup. (4) 20 (1987), no. 3, 325-390.}, so that the Kasparov product $f!\otimes g!$ is equal, in $KK$, to $(g \circ f)!$. This functoriality   allows one to reproduce at the level of $K K$-theory of foliated manifolds the Annals of Mathematics (1968) proof of the Atiyah-Singer index theorem.  

The index theorem for foliated manifolds was extended to foliated spaces by C. Moore and C. Schochet in: Global analysis on foliated spaces. MSRI Publications, 9. Springer-Verlag, New York, 1988.
 
\medskip 
 
 The origin of the Baum-Connes conjecture\endnote{The {\it Baum-Connes conjecture}  was formulated  by Paul Baum and Alain Connes around 1981. It   is a central problem in noncommutative geometry and topology and   suggests   a deep connection between the $K$-theory  of certain operator algebras and the $K$-homology of topological 
spaces. The reader can check the following  sources for more details:\\
A. Connes, \textit{Noncommutative Geometry}, Academic Press, 1994.\\
P. Baum, A. Connes,   \textit{Geometric K-theory for Lie groups and foliations}. Enseign. Math. (2), 46(1-2):3–42, 2000 (preprint available since 1982).  \\ 
P. Baum, A. Connes, N. Higson, \textit{Classifying Space for Proper Actions and $K$-Theory of Group $C^*$-Algebras}, in \textit{$C^*$-Algebras: 1943-1993}, Contemp. Math., vol. 167, pp. 241-291, 1994.\\
A. Valette, \textit{Introduction to the Baum-Connes conjecture}, Lectures in Mathematics ETH Zürich, Birkhäuser,
 2002.\\
 M.~P.~Gomez Aparicio, P.~Julg, A.~Valette, \textit{The Baum-Connes conjecture: an extended survey}. Advances in noncommutative geometry—on the occasion of Alain Connes' 70th birthday, 127-244, Springer, Cham, 2019. }
 came from the case of foliations.  What was realized is that in general for difficult quotients, while it is  very difficult to get functions out of the quotient space, it is very easy to get maps into it, \ie maps which go to the quotient.
 In fact, in the case of foliations $(V, F)$, in order to get a map $f: M \rightarrow V / F$ from a manifold to a leaf space, it is enough to cover $M$ by open sets $\Omega_j$ with maps $f_j: \Omega_j \rightarrow V$ and to provide a one-cocycle ensuring that the maps match in the leaf space. Organizing the geometry of such maps and associating to them the $K$-theory class in the $C^*$-algebra of the foliation coming from their analytic index yields the assembly map, which establishes the link between the world of homotopy theory and noncommutative geometry. 
Let us describe the Baum-Connes conjecture in its simplest form, that is, for discrete groups, using precise technical language.
Let $\Gamma$ be a discrete group. For the sake of simplicity, we assume $\Gamma$ to be torsion-free.
Let $B\Gamma$ denote its classifying space, defined as the quotient of a contractible space by a free and proper action of $\Gamma$.
The Baum-Connes conjecture asserts that the assembly map
\[
\mu: K_*(B\Gamma) \to K_*(C^*_r(\Gamma))
\]
is an isomorphism.
In this formulation, the term on the left, $K_*(B\Gamma)$, represents the $K$-homology of the classifying space, while the term on the right, $K_*(C^*_r(\Gamma))$, signifies the $K$-theory of the reduced group $C^*$-algebra of $\Gamma$.

To elaborate, recall that for a discrete group $\Gamma$, the reduced group $C^*$-algebra, $C^*_r(\Gamma)$, is obtained as the completion of the complex group algebra $\mathbb{C}[\Gamma]$ with respect to the norm induced by the left regular representation on the Hilbert space $\ell^2(\Gamma)$.
This algebra encodes deep dynamical and geometric properties of the group $\Gamma$ and plays a central role in noncommutative geometry.

On the other side of the isomorphism lies the $K$-homology of topological spaces.
This functor is the dual theory to $K$-theory, and its geometric definition is somewhat more subtle.
Intuitively, it classifies abstract elliptic operators.
Concretely, one may employ the geometric description of $K$-homology cycles by Baum and Douglas as triples $(M, E, f)$.
Here, $f: M \to B\Gamma$ is a map from a compact spin$^c$ manifold $M$, endowed with a complex vector bundle $E$, to the classifying space.
This map induces a $\Gamma$-covering $\tilde{M}$ of $M$.
This geometric data allows one to formulate a $\Gamma$-equivariant index problem on $\tilde{M}$, the index of which yields a well-defined element in the target group $K_*(C^*_r(\Gamma))$.
This procedure constitutes the definition of the assembly map $\mu$.

\medskip 
The conjecture was formulated by Baum and Connes in 1981 and had a great impact on the $K$-theory of operator algebras. It was first stated for discrete groups and foliations, and for Lie groups (as the Connes-Kasparov conjecture), and then  generalized (see Baum-Connes-Higson\endnote{P. Baum, A. Connes, N. Higson, \textit{Classifying Space for Proper Actions and $K$-Theory of Group $C^*$-Algebras}, in \textit{$C^*$-Algebras: 1943-1993}, Contemp. Math., vol. 167, pp. 241-291, 1994.} and J.-L. Tu\endnote{J.-L. Tu, {\em The Baum-Connes conjecture for groupoids}, in {\em $C^*$-algebras} (Münster, 1999), 227--242, Springer, Berlin, 2000.}) to the framework of crossed products by locally compact groupoids. It has been a major application of the Kasparov bivariant theory. By its relevance for representation theory of real or $p$-adic Lie groups, the analysis of  discrete groups, quantum groups, group actions,  etc.,  it is one of the most powerful and unifying principles emerging as a link between algebraic topology and analysis.   It holds for almost connected Lie groups and in the amenable framework, and very powerful results have been obtained by Higson, Kasparov and Trout\endnote{N.~Higson, G.~Kasparov and J.~Trout, {\em A Bott periodicity theorem for infinite dimensional Euclidean space}, Advances in Math. 135 (1998), No. 1, 1--40.}, and by Higson and Kasparov\endnote{N.~Higson and G.~Kasparov, {\em E-theory and KK-theory for groups which act properly and isometrically on Hilbert space}, Invent. Math. 144 (2001), no. 1, 23-74.}, but its limits were found where counterexamples for groupoids, and for the conjecture with coefficients, were obtained by Higson, Lafforgue, and Skandalis\endnote{N.~Higson, V.~Lafforgue, G.~Skandalis, {\em Counterexamples to the Baum-Connes conjecture}. Geom. Funct. Anal. 12 (2002), no. 2, 330--354.}. 
The interplay between the world of homotopy theory and noncommutative geometry is best illustrated by the following list of applications of the injectivity or surjectivity of the assembly map:

\medskip 

\begin{itemize}
\item Injectivity: the Novikov conjecture. The homotopy invariance of higher signatures is known at the operator-theoretic level.
When the assembly map is injective, one obtains  the Novikov conjecture at the topological level.
\item Injectivity: the Gromov-Lawson-Rosenberg conjecture. The vanishing of the equivariant index of the Dirac operator for a metric of positive scalar curvature was shown by Rosenberg\endnote{J.~Rosenberg, {\em $C^*$-algebras, positive scalar curvature, and the Novikov conjecture}, Inst. Hautes Études Sci. Publ. Math. No. 58 (1983), 197-212.}. The general conjecture is: Let $M$ be a closed spin manifold  with fundamental group $\Gamma$. If $M$ admits a Riemannian metric with positive scalar curvature, then all higher $\hat{A}$-genera do vanish: $\hat{A}_x(M)=0$ for all $x \in H^*(B \Gamma, \Q)$. It holds when  the assembly map is injective.
\item Surjectivity: the Kadison-Kaplansky conjecture on  the absence of idempotents. It states that if $\Gamma$ is a torsion-free group, then $C_r^*(\Gamma)$ has no non-trivial idempotent. It holds when the assembly map is surjective.
\item Surjectivity: vanishing of a topological Whitehead group. Using the inclusion of $\Gamma$ in the unitary group of $C_r^*(\Gamma)$, one defines the topological Whitehead group  as $K_1\left(C_r^*(\Gamma)\right) /[\Gamma]$  (see the survey by Gomez Aparicio,  Julg and Valette\endnote{See Proposition 4.21 of M.~P.~Gomez Aparicio, P.~Julg, A.~Valette, \textit{The Baum-Connes conjecture: an extended survey}. Advances in noncommutative geometry—on the occasion of Alain Connes' 70th birthday, 127-244, Springer, Cham, 2019.}). The vanishing of this group holds when the assembly map is surjective and $B\Gamma$ has a 2-dimensional model. 
\item Surjectivity: discrete series of semisimple Lie groups. The key results about the completeness of discrete series representations of Lie groups   can be proved using $K$-theory of $C^*$-algebras, and the fact that discrete series define  elements of $K$-theory of $C^*$-algebras,  which are recognizable and  distinct when you take distinct discrete series.
\end{itemize}
\medskip 
There is another whole range  of validity of the  conjecture, the case of Lie groups, which is  known as the Connes-Kasparov conjecture.
That situation is extremely interesting because it holds not only in the case of real Lie groups, but also    for   $p$-adic groups.
And in all these situations, it creates a very non-trivial relation between representation theory and noncommutative geometry.

\medskip

One of the most remarkable achievements is the breakthrough contribution of Vincent Lafforgue, who developed the analogue of the Kasparov bivariant theory in the context of Banach algebras\endnote{V.~Lafforgue, {\em K-th\' eorie bivariante pour les alg\`ebres de Banach, groupo\"ides et conjecture de Baum-Connes. Avec un appendice d'Herv\' e Oyono-Oyono}. (French) J. Inst. Math. Jussieu 6 (2007),  no. 3, 415--451.} and successfully applied this new tool combined with his work on the comparison of $K$-theory in the Banach and $C^*$-contexts. He was able to  overcome  the obstruction given, for discrete groups, by property T of Kazhdan, which had,  from the beginning in the 1980s, forced one to use the reduced $C^*$-algebra of the group as the natural one for the general formulation, but seemed an insurmountable obstacle in general. In a 2002 paper\endnote{V.~Lafforgue, {\em K-th\' eorie bivariante pour les alg\`ebres de Banach et conjecture de Baum-Connes}. Invent. Math. 149 (2002), no. 1, 1--95. },  V. Lafforgue establishes the Baum-Connes conjecture for many groups with property T. In 2002, I. Mineyev and G. Yu showed\endnote{I.~Mineyev, G.~Yu, {\em The Baum-Connes conjecture for hyperbolic groups}, Invent. Math. 149 (2002), no. 1, 97--122.} that hyperbolic groups are strongly bolic in the sense of V. Lafforgue and have property RD, and therefore satisfy the Baum-Connes conjecture. The results of Lafforgue cover not only reductive real and $p$-adic Lie groups but also discrete cocompact subgroups of real Lie groups of real rank one and discrete cocompact subgroups of $S L_3$ over a local field. 
Finally in a 2012 paper\endnote{V.~Lafforgue, {\em La conjecture de Baum-Connes \`a coefficients pour les groupes hyperboliques}. (French) [The Baum-Connes conjecture with coefficients for hyperbolic groups] J. Noncommut. Geom. 6 (2012), no. 1, 1--197.},   V. Lafforgue proved the Baum-Connes conjecture with coefficients for hyperbolic groups, a stunning positive result.
The lattices in higher rank Lie groups appeared very difficult to reach but in a recent preprint\endnote{Q.~Ma, S.~Tiwari, G.~Yu, {\em Decay rate and the Baum-Connes conjecture for high rank cocompact lattices}, arXiv:2612.24252.} Qiaochu Ma, Shivam Tiwari, and Guoliang Yu prove the Baum-Connes conjecture for cocompact lattices in Lie groups with finitely many connected components whose identity component is reductive! More generally, they prove the conjecture for cocompact lattices in finite products whose factors are such Lie groups or algebraic groups over nonarchimedean local fields whose algebraic identity component is reductive.

\section{Cyclic cohomology and higher index theory} \label{secthigherindex}

The necessity for a ``higher'' index theory becomes manifest when one considers the longitudinal index theorem for foliations.
As discussed in Section \ref{bcdream}, the initial formulation relied heavily on the existence of a transverse measure.
However, such measures are not guaranteed; indeed, in the ubiquitous ``type III'' situations often encountered in geometry, they are absent.
The restriction to the type II case appeared to be a significant limitation until it was understood that one could bypass the need for a transverse measure by formulating the index theorem directly in terms of $K$-theory, a perspective developed in  joint work of A. Connes and G. Skandalis\endnote{A.~Connes and G.~Skandalis. {\em The longitudinal index theorem for foliations}.  Publ. Res. Inst. Math. Sci. Kyoto, {\bf 20} (1984), 1139-1183.}.

\medskip 

Nevertheless, the transition to $K$-theory replaces scalar invariants with structural ones.
To recover meaningful numerical indices from these classes, one must employ the pairing of $K$-theory with cyclic cohomology.
Historically, the first applications of this strategy appeared in the work of A. Connes concerning the transverse fundamental class\endnote{A.~Connes. {\em  Cyclic cohomology and the transverse fundamental class of a foliation.} Geometric methods in operator algebras (Kyoto, 1983), pp. 52-144,  Pitman Res. Notes in Math., 123, Longman, Harlow, 1986.}.
Conceptually, the extraction of numbers from this higher index unfolds in a triptych of steps:
\begin{enumerate}
    \item \emph{Analytic construction:} Establishing the analytic index as a well-defined element within the $K$-theory of a suitable operator algebra (typically the $C^*$-algebra associated with the geometric context).
    \item \emph{Geometric pairing:} Computing the pairing of this analytic index with cyclic cocycles via explicit geometric formulae, echoing the spirit of the original Atiyah-Singer results.
    \item \emph{Well-definedness of the pairing:} Demonstrating that the algebraic pairing with the cyclic cocycle is legitimate at the level of the $K$-theory of the $C^*$-algebra.
\end{enumerate}
It is crucial to note that while the second step is algebraic and computational, the first and third are deeply analytic.
The third step, in particular, often presents the most formidable technical hurdles.

\medskip 

The power of this framework was demonstrated early on.
It led to results such as the vanishing of the $\hat{A}$-genus for compact manifolds with a spin foliation of leafwise positive scalar curvature by A. Connes, W. Zhang, M.-T. Benameur,  and J. Heitsch\endnote{A.~Connes. {\em Cyclic cohomology and the transverse fundamental class of a foliation.} Geometric methods in operator algebras (Kyoto, 1983), pp. 52-144, Pitman Res. Notes in Math., 123, Longman, Harlow, 1986.     W.~Zhang, {\em  Positive scalar curvature on foliations}. Ann. of Math. (2) 185 (2017), no. 3, 1035--1068. M.-T.~Benameur, J.~Heitsch, {\em Enlargeability, foliations, and positive scalar curvature}. Invent. Math. 215 (2019), no. 1, 367--382.  }, and essentially is the only known approach to the Novikov conjecture for Gelfand-Fuchs classes, an approach pioneered by A. Connes\endnote{A.~Connes. {\em Cyclic cohomology and the transverse fundamental class of a foliation.} Geometric methods in operator algebras (Kyoto, 1983), pp. 52-144, Pitman Res. Notes in Math., 123, Longman, Harlow, 1986. }.   
This latter result highlights the unique efficiency of cyclic cohomology and served as the inspiration for the proof by Gong, Wu, and Yu of the Novikov conjecture for geometrically discrete subgroups of volume-preserving diffeomorphisms of a closed manifold\endnote{S.~Gong, J.~Wu and G.~Yu, {\em The Novikov conjecture, the group of volume preserving diffeomorphisms and Hilbert-Hadamard spaces}, arXiv:1811.02086.}. Furthermore, M. Puschnigg made pivotal contributions to the difficult third step mentioned above\endnote{M.~Puschnigg, {\em The Kadison-Kaplansky conjecture for word-hyperbolic groups}. Invent. Math. 149 (2002), no. 1, 153--194. M.~Puschnigg, {\em  Asymptotic cyclic cohomology.} Lecture Notes in Mathematics, 1642. Springer-Verlag, Berlin, 1996. xxiv+238 pp. M.~Puschnigg, {\em New holomorphically closed subalgebras of $C^*$-algebras of hyperbolic groups}. Geom. Funct. Anal. 20 (2010), no. 1, 243--259.}, utilizing these techniques to prove the Kadison-Kaplansky conjecture for torsion-free hyperbolic 
groups,   establishing that the reduced group $C^*$-algebra is devoid of non-trivial idempotents.

\medskip

In October 2026, OpenAI announced that an internal AI model had
produced mathematical manuscripts claiming counterexamples to the
Baum-Connes and Kadison-Kaplansky conjectures.\endnote{%
OpenAI, \textit{Sharing AI progress in mathematics}, 6 October 2026,\newline
\url{https://openai.com/index/sharing-ai-progress-in-mathematics/}.}
The three manuscripts grouped under item~285 of its research catalog
address the coefficient-free reduced Baum-Connes conjecture through
two distinct constructions: one exhibiting a failure of rational
injectivity of the assembly map, and another exhibiting a failure
of surjectivity. In particular, the claimed failure of rational
injectivity occurs for a finitely generated torsion-free group.
A separate construction is claimed to give a torsion-free group $\Gamma$ whose
reduced group $C^*$-algebra $C_r^*(\Gamma)$ contains a projection
other than $0$ and $1$, contrary to the Kadison-Kaplansky
conjecture.\endnote{%
OpenAI, \textit{Research Catalog}, item~285,
``Counterexamples to Baum--Connes and Kadison--Kaplansky,''
\url{https://github.com/openai/math/blob/main/overview.tex}.}
 The announcement must, however, be distinguished
from independent verification of the proofs: OpenAI explicitly notes
that the collection contains results at different stages of verification
and that some unformalized results may contain errors.\endnote{%
See the verification notice in the OpenAI mathematics repository,
\url{https://github.com/openai/math}.}

\medskip

The theoretical infrastructure has also been refined.
R. Meyer fully developed cyclic theory within the context of bornological algebras\endnote{R.~Meyer, {\em Local and analytic cyclic homology}. EMS Tracts in Mathematics, 3. European Mathematical Society (EMS), Zurich, 2007. viii+360 pp.},   introducing the notion of analytic nilpotence to leverage the Cuntz-Quillen approach.
Simultaneously, H. Moriyoshi and P. Piazza established a higher index analogue of the Atiyah-Patodi-Singer formula for foliations via the Godbillon-Vey cocycle\endnote{H.~Moriyoshi, P.~Piazza, {\em Eta cocycles, relative pairings and the Godbillon-Vey index theorem}, Geometric and Functional Analysis, December 2012, Volume 22, Issue 6, pp. 1708--1813. H.~Moriyoshi, P.~Piazza, {\em Relative pairings and the Atiyah-Patodi-Singer index formula for the Godbillon-Vey cocycle.}  Noncommutative geometry and global analysis, 225--247, Contemp. Math., 546, Amer. Math. Soc., Providence, RI, 2011.}. 
In a parallel development, N. Higson and J. Roe constructed an analytic mirror to surgery theory\endnote{N.~Higson,  J.~Roe, {\em   Mapping surgery to analysis. I. Analytic signatures.} K-Theory 33 (2005), no. 4, 277-299.  N.~Higson,  J.~Roe, {\em   Mapping surgery to analysis. II. Geometric signatures.}  K-Theory 33 (2005), no. 4, 301-324.  N.~Higson,  J.~Roe, {\em  Mapping surgery to analysis. III. Exact sequences.} K-Theory 33 (2005), no. 4, 325--346. }.
By defining analytic analogues of algebraic Poincar\'e complexes, they demonstrated that the signature of such complexes,  living in the $K$-theory of the appropriate $C^*$-algebra,  is a bordism and homotopy invariant.
Their construction of a diagram, commutative after inverting 2, mapping the Wall surgery exact sequence to an analytic surgery sequence represents a significant advance over previous results by J. Rosenberg\endnote{J.~Rosenberg,  {\em Analytic Novikov for topologists.} Novikov conjectures, index theorems and rigidity, Vol. 1 (Oberwolfach, 1993), 338--372, Cambridge Univ. Press, Cambridge, 1995.}.  
For a comprehensive introduction to primary higher index theory and the local index formula in noncommutative geometry, we refer the reader to the survey by E. van Erp and A. Gorokhovsky\endnote{A.~Gorokhovsky, E.~van Erp,  {\em Index theory and noncommutative geometry: a survey}. Advances in Noncommutative Geometry, Springer, 
2019.}.  

\medskip

We now turn our attention to the fascinating realm of \textit{secondary} higher index theory, which has seen remarkable recent activity by P. Piazza, T. Schick, Z. Xie, G. Yu, H. Moriyoshi,  and  A. Gorokhovsky\endnote{P.~Piazza,  T.~Schick, {\em Rho-classes, index theory and Stolz' positive scalar curvature sequence}. J. Topol. 7 (2014), no. 4, 965--1004. 
     Z.~Xie, G.~Yu, {\em A relative higher index theorem, diffeomorphisms and positive scalar curvature}. Advances in Math, 250 (2014), 35--73.
 Z.~Xie, G.~Yu, {\em Higher rho invariants and the moduli space of positive scalar curvature metrics,} arXiv:1310.1136. Z.~Xie, G.~Yu, {\em Positive scalar curvature, higher rho invariants and localization algebras}. Advances in Math, 262 (2014), 823-866.  H.~Moriyoshi, P.~Piazza, {\em Eta cocycles, relative pairings and the Godbillon-Vey index theorem}, Geometric and Functional Analysis, December 2012, Volume 22, Issue 6, pp. 1708--1813. A.~Gorokhovsky, H.~Moriyoshi, P.~Piazza, {\em A note on the higher Atiyah-Patodi-Singer index theorem on Galois coverings}. J. Noncommut. Geom. 10 (2016), no. 1, 265--306. A.~Gorokhovsky, {\em Secondary characteristic classes and cyclic cohomology of Hopf algebras}. 
Topology 41 (2002), no. 5, 993--1016.}. 
This theory comes into play precisely when the primary index vanishes, such as in the case of positive scalar curvature or, in the relative setting, for the signature of homotopy equivalent manifolds.
In these ``null'' situations, a secondary invariant emerges: the higher rho-invariant, first introduced by Higson and Roe\endnote{N.~Higson, J.~Roe. {\em K-homology, assembly and rigidity theorems for relative eta invariants}. Pure Appl. Math. Q., 6(2, Special Issue: In honor of Michael Atiyah and Isadore Singer):555--601, 2010.   N.~Higson, J.~Roe, {\em Mapping surgery to analysis. III. Exact sequences.} K-Theory 33 (2005), no. 4, 325--346.}.  
We refer the reader to the splendid survey by Z. Xie and G. Yu\endnote{Z.~Xie, G.~Yu, {\em Higher invariants in  noncommutative geometry}. Advances in Noncommutative Geometry, Springer, 
2019.}    for a detailed account, but we must highlight several profound advances.

\medskip

Piazza and Schick\endnote{P.~Piazza, T.~Schick, {\em Rho-classes, index theory and Stolz' positive scalar curvature sequence}. J. Topol. 7 (2014), no. 4, 965--1004.},  
as well as Yu and Xie\endnote{Z.~Xie, G.~Yu, {\em A relative higher index theorem, diffeomorphisms and positive scalar curvature}. Advances in Math, 250 (2014), 35--73.
 Z.~Xie, G.~Yu, {\em Higher rho invariants and the moduli space of positive scalar curvature metrics}, arXiv:1310.1136.
 Z.~Xie, G.~Yu, {\em Positive scalar curvature, higher rho invariants and localization algebras}. Advances in Math, 262 (2014), 823-866.}, have developed sophisticated secondary invariants utilizing the group $C^*$-algebra of Galois covers to analyze the connected components of the space of positive scalar curvature metrics.
Notably, Xie and Yu established in full generality, extending the even-dimensional theorem of Piazza and Schick, the connection between the higher index of the Dirac operator on a spin manifold with boundary and the higher rho-invariant of the boundary operator, provided the boundary carries a metric of positive scalar curvature.
Furthermore, a longstanding open question was settled in joint work of S. Weinberger, G. Yu, 
and Z. Xie\endnote{S.~Weinberger, Z.~Xie, G.~Yu, {\em Additivity of higher rho invariants and nonrigidity of topological manifolds}. Comm. Pure Appl. Math. 74 (2021), no. 1, 3-113, arXiv:1608.03661.}, 
showing that the higher rho-invariant acts as a group homomorphism.
This result has powerful applications to the non-rigidity of topological manifolds; it provides a lower bound for the size of the reduced structure group of a closed oriented topological manifold based on the torsion elements of the fundamental group.

\medskip 

Finally, we note that the ``third step'' of the general strategy reappears here: one pairs the rho-invariant with cyclic cohomology to extract numerical values.
In joint work\endnote{X.~Chen, J.~Wang, Z.~Xie  and G.~Yu, {\em Delocalized eta invariants, cyclic cohomology and higher rho invariants}, arXiv:1901.02378.}, X. Chen, J. Wang, Z. Xie,  and G. Yu compute, for hyperbolic groups, 
 the pairing of delocalized cyclic cocycles with higher rho-invariants in terms of delocalized eta invariants.
Crucially, these eta invariants formed the basis of a new test for the Baum-Connes conjecture
 in a paper\endnote{Z.~Xie and G.~Yu, {\em Delocalized eta invariants, algebraicity, and K-theory of group $C^*$-algebras}, arXiv:1805.07617.}, 
 where Z. Xie and G. Yu show that if the conjecture holds, these invariants must be algebraic.

\section{The quantum formalism and its infinitesimal variables}

\begin{quote}
{\it ``And what are these fluxions? The velocities of evanescent increments? And what are these same evanescent increments? They are neither finite quantities, nor quantities infinitely small, nor yet nothing. May we not call them the ghosts of departed 
quantities?"}\\ 
--- Bishop George Berkeley
\end{quote}

Let us start  by explaining the formalism of quantum mechanics and
how it provides a natural home for the notion of infinitesimal
variable which is at the heart of the {\it calculus} of Newton and Leibniz. 
One essential difference between the way Newton and Leibniz treated
infinitesimals is that for Newton an infinitesimal is a {\em
variable}. More precisely, according to Newton, in A. N. Krylov's words\endnote{See A.
N.~Krylov,  {\em Leonhard Euler}. Talk given on October 5,  1933,
translated by N. G. Kuznetsov, in {\em Euler. On the occasion of his 300th birthday}, St. Petersburg, 2007 (Zbl 1128.01019).   
Krylov was the definitive Russian translator of Newton's \textit{Principia} (translation published 1915--1916). In his 1933 address, Krylov argued that the rigorous foundations of calculus (usually attributed to 19th-century mathematicians like Cauchy or Weierstrass) were already present in Newton's work. 
Therefore, the quotes  are not \textit{literal} translations of Newton's Latin text. Instead, they are Krylov's \emph{modernized paraphrasing} of Newton's geometric concepts into the language of function theory. In the first quote:
\begin{quote}
``In a certain problem, a variable is the quantity that takes an infinite number of values which are quite determined by this problem and are arranged in a definite order.''
\end{quote}
Krylov interprets Newton's kinematic definition (a quantity flowing in time) as being mathematically equivalent to a set of values ``arranged in a definite order.'' Krylov's phrasing here is heavily influenced by the function theory definitions of the early 20th century.
The second quote from Krylov corresponds to Lemma I in Book I, Section I of the \textit{Principia}.}:

\begin{quote} {\it ``In a certain problem, a variable is the quantity that takes an
infinite number of values which are quite determined by this problem
and are arranged in a definite order."} \end{quote}

 Each of these values is
called a particular value of the variable.

\begin{quote} {\it ``A variable is called  `infinitesimal'  if among its
particular values one can be found such that this value itself and
all following it are smaller in absolute value than an arbitrary
given number."} \end{quote}

Newton conceived calculus in terms of motion and time, introducing the notion of ``fluxions'' to represent instantaneous rates of change. A variable quantity \( x \) was thought of as flowing (hence ``fluxion'') over time, and its rate of change was denoted as \( \dot{x} \). Newton's approach relied heavily on geometric intuition and the physical interpretation of quantities, focusing on dynamic processes rather than static relations. Newton preferred to avoid metaphysical debates about infinitesimals, treating them as quantities that vanish in the limit. His ``method of first and last ratios'' prefigures the modern limit concept.
Leibniz, in contrast, formalized calculus using infinitesimal increments. He introduced the notation \( dx \) and \( dy \) to denote infinitesimally small changes in \( x \) and \( y \), respectively. The derivative was expressed as the ratio \( \frac{dy}{dx} \), which emphasized relationships between variables. Leibniz's notation was algebraic and symbolic, enabling a more general and abstract approach compared to Newton's physically grounded methods. Leibniz treated infinitesimals as useful fictions, well founded in their use, and argued they could be manipulated rigorously under certain rules.

\medskip 

The differences between Newton and Leibniz persisted for centuries, amplified by a personal and nationalistic dispute over priority. The development of rigorous foundations for calculus in the 19th and 20th centuries, through the work of Cauchy, Weierstrass, and others, addressed many philosophical and mathematical ambiguities:
\begin{itemize}
    \item Infinitesimals were replaced by the \(\epsilon\)-\(\delta\) framework of limits.
    \item Modern non-standard analysis, introduced by Abraham Robinson, revived infinitesimals as logically consistent entities, validating Leibniz's intuition within a rigorous framework.
\end{itemize}

In the standard mathematical formulation where variables represent maps from a set $X$ to the real numbers $\R$, the domain $X$ must be uncountable if a variable possesses a continuous range. Consequently, for any discrete variable (having a countable range) defined on this same domain, the multiplicities (pre-images) of observable values cannot remain finite nor even countable. This creates a conceptual asymmetry, suggesting that discrete and continuous variables cannot coexist on equal footing within this modern formalism.

\medskip 

This difficulty, however, is resolved by the formalism of quantum mechanics, which treats continuous and discrete variables within a unified framework.

\medskip 

In quantum mechanics, the paradigm shifts regarding observable quantities. While classically described as real-valued functions on a set,  namely maps from that set to real numbers,  quantum mechanics replaces this notion of a ``real variable'' with a \textit{selfadjoint operator} on a Hilbert space. 

\medskip 

If we were restricted to finite-dimensional Hilbert spaces, a real variable would simply be a Hermitian matrix. However, to allow for greater generality, it is necessary to utilize a separable infinite-dimensional complex Hilbert space. In this setting, all standard attributes of real variables find a perfect quantum mechanical analogue: the \textit{range} corresponds to the \textit{spectrum} of the operator, and the number of times a value is reached corresponds to the \textit{spectral multiplicity}.

\medskip 

During the early development of quantum mechanics, physicists possessed a clear intuition of this analogy, referring to operators in Hilbert space as $q$-numbers. Surprisingly, this framework provides a natural home for ``infinitesimal variables.'' 

\medskip

Indeed, it is possible for an operator to be ``smaller than $\epsilon$ for any $\epsilon$'' without actually being zero. This phenomenon occurs when the size\endnote{The size $\Vert T\Vert$ of an operator is defined as the square root of the spectral radius of $T^*T$.} of the operator, when restricted to subspaces of finite codimension, tends to zero as the subspaces decrease (under a natural filtration by inclusion).

\medskip

Such operators are termed ``compact,'' and they share\endnote{%
A \emph{compact operator} on a Hilbert space \( \mathcal{H} \) is a bounded linear operator \( T: \mathcal{H} \to \mathcal{H} \) such that the image of the unit ball under \( T \) is relatively compact. This means that the closure of \( T(\{x \in \mathcal{H} : \|x\| \leq 1\}) \) is compact in \( \mathcal{H} \).
Equivalently, an operator \( T \) is compact if for every bounded sequence \( \{x_n\} \subset \mathcal{H} \), the sequence \( \{T(x_n)\} \) has a convergent subsequence in \( \mathcal{H} \). 
 Compact operators form a closed two-sided ideal in the ring of all bounded operators on $\mathcal{H}$. 
They can be viewed as generalizations of finite-rank operators, where the image of \( T \) lies in a finite-dimensional subspace of \( \mathcal{H} \).}
 with naive infinitesimals all expected algebraic properties. In fact, they comply exactly with the definition of infinitesimal variables attributed to Newton, as the list of their characteristic values constitutes a sequence decreasing to $0$. All expected algebraic rules,   such as infinitesimal $\times$ bounded $=$ infinitesimal,  are fulfilled. The only property of the naive infinitesimal calculus that must be abandoned is commutativity.

\medskip

It is only by abandoning commutativity that variables with a continuous range can coexist with variables having a purely discrete spectrum of finite multiplicity. In the classical formulation of variables as maps from a set $X$ to the real numbers $\R$, we observed above that discrete variables cannot coexist with continuous variables. The uniqueness of the separable infinite-dimensional Hilbert space resolves this problem. It is precisely this uniqueness that permits the coexistence of the discrete and the continuous. For instance, we may realize the Hilbert space as $\cH \cong L^2[0, 1]$, the space of square-integrable functions on the interval, where the position operator $q$ (multiplication by $x$) serves as a continuous variable:
$$ \cH \cong L^2[0, 1], \quad (q \psi)(x) = x \psi(x). $$
However, this same space is isomorphic to $\ell^2(\N)$, the space of square-summable sequences. Within this realization, we find the discrete variable defined by multiplication by $n$.

\medskip

Thus, the quantum mechanical formalism provides the correct generalization of a real variable without losing the conceptual utility of the classical $f:X\to \R$ formalism. The set of values of a variable remains the spectrum of the corresponding operator, which can always be represented as a function $f:X\to \R$. The crucial distinction is that the domain $X$, namely the spectral representation, depends on the specific operator considered. The spectral multiplicity (an integer or infinity) corresponds to the number of times a value is reached.

\medskip

This unification comes with a single necessary nuance: a variable with a continuous spectrum cannot commute with a variable having a purely discrete spectrum of finite multiplicity. If they did commute, they would share a common spectral representation (a single common $X$), which would reintroduce the original contradiction between the discrete and the continuous.

\medskip

At a philosophical level, there is something deeply satisfactory regarding the \textit{variability} of quantum mechanical observables. Usually, when we are pressed to explain the cause of variability in the external world, the answer that comes naturally to mind is simply: \textit{the passing of time}.

\medskip

However, the quantum world provides a more subtle answer. The \textit{reduction of the wave packet}, which occurs in any quantum measurement, is nothing other than the replacement of a ``$q$-number'' by an actual number chosen from the elements of its spectrum. Thus, there is an intrinsic ``variability'' in the quantum world that is not reducible to classical concepts. The results of observations are intrinsically \textit{variable} quantities to the extent that their values cannot be reproduced from one experiment to the next, yet, when taken all together, they constitute a $q$-number.

\medskip

One of the remarkable and unexpected features of quantum mechanics is the inability to replicate the outcomes of microscopic experiments. Even a simple experiment involving a single slit, where electrons or photons pass through a narrow opening comparable to their wavelength, yields unpredictable results regarding the exact position where particles will land on a target beyond the slit. The principles of quantum mechanics dictate that while the probability of a particle arriving somewhere can be predicted, the precise location it will land on cannot be reproduced. This inherent randomness in quantum physics offers the potential for generating true random numbers, making it the preferred choice for applications requiring unpredictable randomness\footnote{For more on this see: B. Sanguinetti,  A.  Martin,   H.  Zbinden,  and N.  Gisin, {\it Quantum Random Number Generation on a Mobile Phone}, Physical Review X, 4(3), 031056, 2014.}.

\begin{figure}[H]
\begin{center}
\includegraphics[width=0.95\textwidth]{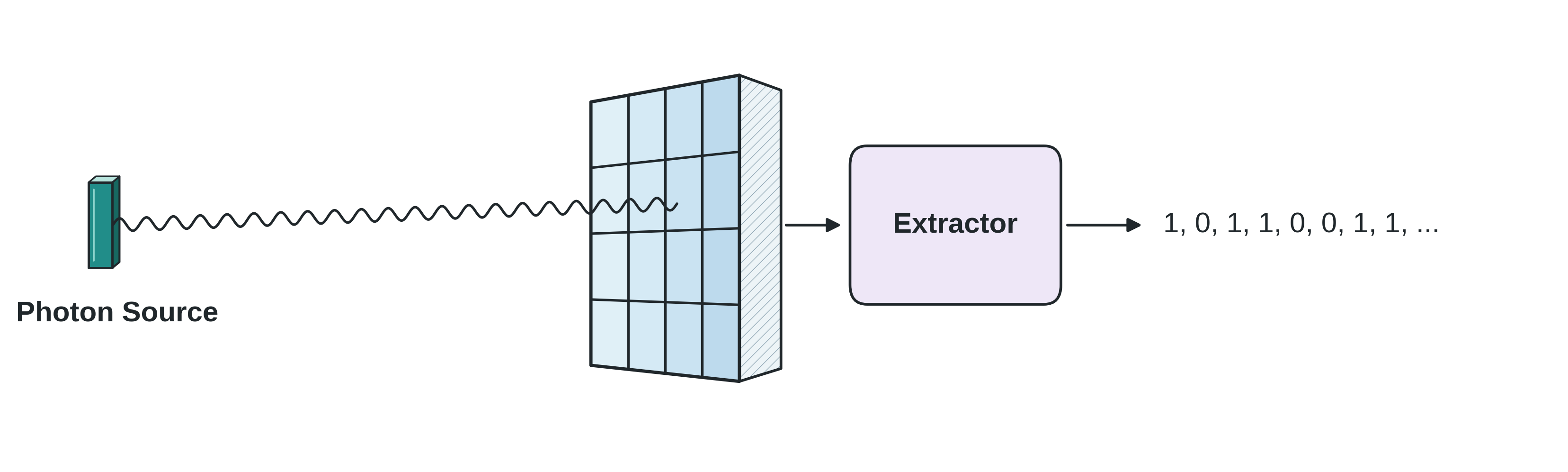}\\
\caption{A quantum random number generator.}
\end{center}
\label{fig:qrng}
\end{figure}

\medskip

We have seen that \textit{compact operators} are the perfect analogues of infinitesimals as envisioned by Newton, though he was, of course, unable to realize them within the mathematics of his time. In fact, compact operators share many properties with infinitesimals: not only do they form an ideal, but they also possess an order. For instance, an infinitesimal has order 1 if its characteristic values (singular values) decay as:
$$ s_n =  \mathcal{O} \left( \frac{1}{n}\right),$$
and, in general, is of order $\alpha$ if:
$$ s_n =  \mathcal{O} \left(\frac{1}{n^{\alpha}}\right).$$
We find that these orders combine in the expected manner: the sum of infinitesimals of order $\alpha$ is also of order $\alpha$ and if one multiplies an infinitesimal of order $\alpha$ by an infinitesimal of order $\beta$, the result is an infinitesimal of order $\alpha + \beta$.

\medskip

The question then arises: what becomes of \textit{integration}? We shall address this question in detail in the next section, but suffice it to say the following. It turns out that there exists a universal integral, the \textit{Dixmier trace}, which Jacques Dixmier discovered in the 1960s while constructing an exotic trace on operators! Thanks to this integral, we can integrate first-order infinitesimals by extracting the coefficient of the logarithmic divergence that appears in the calculation of the ordinary trace (due to the divergence of the harmonic series $1/n$).\endnote{%
The \emph{Dixmier trace} is a type of \emph{singular trace} defined on a specific class of compact operators on a Hilbert space. Introduced by Jacques Dixmier in 1966, it plays a crucial role in noncommutative geometry, particularly in analyzing operators that are not of trace class but whose singular values possess meaningful asymptotic behavior. Unlike the usual trace, the Dixmier trace captures the logarithmic growth of the partial sums of eigenvalues. (See also Section \ref{qcalculus} in this chapter for the general definition.)

Let \( \mathcal{H} \) be a Hilbert space, and let \( T \geq 0 \) be a non-negative compact operator on \( \mathcal{H} \). The operator \( T \) is called \emph{measurable} if the limit
\[
\lim_{N \to \infty} \frac{1}{\log N} \sum_{n=1}^{N} \mu_n(T) \quad \text{exists},
\]
where $\mu_n(T)$ are the eigenvalues of $T$ arranged in decreasing order and repeated according to multiplicity. The Dixmier trace of \( T \), denoted \( \text{Tr}_\omega(T) \), is then defined as:
\[
\text{Tr}_\omega(T) = \lim_{N \to \infty} \frac{1}{\log N} \sum_{n=1}^{N} \mu_n(T).
\]
As a simple example, consider the operator \( T \) on \( \ell^2(\mathbb{N}) \), the Hilbert space of square-summable sequences, defined by:
\[
T(e_n) = \frac{1}{n} e_n,
\]
where \( \{e_n\} \) is the standard orthonormal basis. While the ordinary trace of \( T \) diverges, the Dixmier trace exists and is given by:
\[
\text{Tr}_\omega(T) = \lim_{N \to \infty} \frac{1}{\log N} \sum_{n=1}^{N} \frac{1}{n} = 1.
\]
Thus, \( T \) has a Dixmier trace equal to 1.}

\medskip

We thus discover that there is a \textit{universal integral} defined for these infinitesimals. For infinitesimals $T$ of order 1, this integral is given by the \textit{logarithmic divergence} of the series defining the standard trace $\text{Tr}(T)$:
$$ \int\!\!\!\!\!\!  \stackrel{-}{} T := \text{coefficient of } \log \Lambda \text{ in } \text{Trace}_{\Lambda} (T). $$
In this formula, $\Lambda$ represents a cutoff parameter, and $\text{Trace}_{\Lambda}(T)$ denotes the partial sum of the eigenvalues of the positive operator $T$ up to the index $\Lambda$.

\medskip

As a simple example, for a positive infinitesimal $T$ with singular values $s_n \sim \frac{1}{n}$, we obtain:
$$ \int\!\!\!\!\!\!  \stackrel{-}{} T = 1,$$
since we know that:
$$ \sum_{k=1}^{\Lambda}  \frac{1}{k}  \sim \log \Lambda,     \quad \quad \Lambda \to \infty.$$
It is important to note that we do not assume strict equality $s_n =\frac{1}{n}$; precise asymptotic equivalence is sufficient to compute the integral. This is highly significant, as it signals the \textit{computability} of the Dixmier trace, in contrast to the rigid and less computable nature of the ordinary trace. Furthermore, one should note that if an operator is trace class, its Dixmier trace is zero. In a sense, this integral represents the most general process for passing from the quantum world to the classical world: under the Dixmier trace, all the tiny nuances of the quantum world become negligible, and one proceeds as in ordinary classical calculus. The Dixmier trace is particularly useful in noncommutative geometry, where it allows one to evaluate operators that lack a finite trace yet possess a meaningful ``size'' regarding the asymptotic decay of their spectrum.

\medskip

A rigorous examination of numerous examples reveals that most standard geometric integrals can, in fact, be expressed as Dixmier traces of operators acting as infinitesimals of order $1$. This realization introduces a profound conceptual shift: the integration symbol and the infinitesimal entity are now mathematically distinct.

\medskip

In the standard formulation of calculus, the integral is typically defined as a monolithic package determined by the measure; the symbol $\int$ and the measure $d\mu$ are intertwined components of a single linear functional. Here, purely within the operator framework, we assign independent, operational meanings to the integral sign $ \int\!\!\!\!\!\!  \stackrel{-}{} $ (as the Dixmier trace) and to the infinitesimal variable (as a compact operator). They are separate entities. The infinitesimal exists as an operator regardless of whether it is integrated, restoring the intuitive separation present in the early calculus of Leibniz.

\begin{figure}[H]
\begin{center}
\includegraphics[scale=0.9]{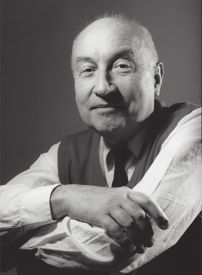}\\
\caption{Jacques Dixmier}
\end{center}
\end{figure}

\medskip

\section{Quantized calculus}\label{qcalculus}
\begin{quote}
{\it ``First quantization is a mystery, but second quantization is a functor."}\\
--- Ed Nelson
\end{quote}
In Section \ref{DiracQA},   we  saw  that the first attempt to quantize the differential calculus was by Paul Dirac in his very first paper on quantum mechanics  in 1925.  Instead of the commutative algebra of functions, he considered  the  algebra of matrices  $M_n (\mathbb{C}),$ where $n$ is typically infinite for him,  and called  the elements of this algebra  {\it quantum variables}.  He then looked  for linear maps,  which he called   {\it quantum differentials}  and denoted by 
$$  \frac{d}{dv}: M_n (\mathbb{C}) \to M_n (\mathbb{C}),$$
 that  satisfy  the Leibniz rule of  derivatives, i.e.
$$ \frac{d}{dv} (xy)  =\frac{d}{dv}  x \cdot y   + x    \frac{d}{dv} y,$$
for all quantum variables $x, y$. Remarkably, he  found   that the most general  quantum differential is a 
{\it commutator}  of the form
$$ \frac{d x}{dv}  =  xa-ax = [x, a],$$
for a fixed quantum variable  $a$. 
In modern terms, he had shown that any {\it derivation} of a matrix algebra is {\it inner}.  Dirac noticed the similarity between the commutator in a noncommutative algebra and the Poisson bracket of classical mechanics, and  this allowed him to formulate his {\it quantization rules}, rules that were meant to help  with  finding  the quantum analogue of a classical system, but  fell  short,  as later was shown
 by `no-go theorems'.\endnote{
The Groenewold-Van Hove no-go theorem is a fundamental result in the mathematical foundations of quantum mechanics, concerning the quantization of classical mechanics. It states that it is impossible to define  a consistent quantization of all observables (functions) on a classical phase space while preserving the algebraic structure and irreducibility. This result highlights intrinsic limitations in the transition from classical to quantum mechanics. Dirac 
quantization aims to replace classical observables (functions on phase space) with quantum observables (operators on a Hilbert space), preserving the physical and mathematical structures. Given a classical phase space \((\mathbb{R}^{2n}, \omega)\) with the standard symplectic form \(\omega = \sum_{i=1}^n dp_i \wedge dq_i\),    the  {\it  Poisson bracket}  of functions \(f, g \in C^\infty(\mathbb{R}^{2n})\)  is defined as
\[
\{f, g\} = \sum_{i=1}^n \left( \frac{\partial f}{\partial q_i} \frac{\partial g}{\partial p_i} - \frac{\partial f}{\partial p_i} \frac{\partial g}{\partial q_i} \right).
\]
An ideal  quantization map  \(Q\)  should assign to each classical observable \(f\) an  operator \(Q(f)\) on a Hilbert space such that:
\begin{enumerate}
    \item \(Q(1) = I\), where \(I\) is the identity operator.
    \item \(Q\) is linear: \(Q(af + bg) = a Q(f) + b Q(g)\) for \(a, b \in \mathbb{R}\).
    \item The commutator of quantum operators reflects the classical Poisson bracket:
    \[
    [Q(f), Q(g)] = i\hbar Q(\{f, g\}).
    \]
    \item The representation \(Q\) is irreducible in a suitable sense. 
\end{enumerate}
The {\it no-go theorem}  states that such a quantization \(Q\) cannot consistently exist for all functions \(f, g \in C^\infty(\mathbb{R}^{2n})\) when \(n \geq 1\). It is possible to define \(Q\) for a subset of observables, such as polynomials of degree \(\leq 2\), but extending \(Q\) to the full algebra introduces inconsistencies. The result emphasizes that quantum mechanics cannot fully replicate classical mechanics, highlighting the need for a fundamentally different framework.
 Despite their limitations, quantization methods, including Weyl quantization, serve as valuable tools for understanding quantum phenomena and designing quantum systems.}
He also noticed that  quantum differentials, in general, do not commute:
$$ \frac{d^2 x}{dudv} \neq \frac{d^2 x}{dvdu}.$$
Classically,  and over a flat space,  however, covariant derivatives  of course do commute. In fact this commutation is an avatar of 
flatness in the sense that  
over a curved space, covariant derivatives typically do not commute.  This  suggests  that a quantum space is inherently  curved in some sense by virtue of its noncommutativity. Now, the above purely algebraic setting of noncommutative algebras and derivations on them was enough for the purposes of the quantum mechanics that Dirac had in mind,  but this framework is certainly  not adequate for doing  analysis and geometry on noncommutative spaces. Let us explain this point. 

\medskip 
The calculus pioneered by  Newton and Leibniz underwent a profound transformation from the late 19th century on and evolved  into a sophisticated differential and integral calculus applicable to smooth (Riemannian) manifolds. This evolution introduced a host of esoteric  concepts such as differential forms, exterior derivatives, Stokes's  formula, connection and curvature formalism, the theory of characteristic classes developed by Chern and Weil, de Rham cohomology,  Hodge theory, and all that. Together, these concepts constitute a comprehensive framework for doing  topology, geometry and analysis  on manifolds, thus fulfilling Riemann's visionary conception of space as a manifold.
Now, turning our attention to noncommutative geometry, we inquire whether a similarly rich arsenal of concepts and tools exists to probe a noncommutative space.  The  answer  is yes,  and this arsenal is collectively called {\it quantized calculus,}  a  theory  encompassing a sophisticated array  of mathematical constructs and techniques,   and, as we shall see, it goes far beyond the simple algebraic calculus of Dirac we sketched above.

\medskip 
Let us now introduce the quantized calculus. Besides the representation $\pi$ of an involutive algebra $\cA$ in a Hilbert space $\cH$ (which will allow us to simplify notations by dealing directly with the algebra $\pi(\cA)$),   the key ingredient to develop the calculus is a selfadjoint unitary $F$, $F=F^*$, $F^2=1$, acting in the same Hilbert space $\cH$ and almost commuting with the algebra, \ie the following commutators are compact operators:
\begin{equation} \label{psabl}
[F, \,  a]=Fa -aF \in \mathcal{K}(\mathcal{H}), \  \  \forall a\in \cA.
\end{equation}
Such a triple $(\cA,\cH,F)$ is called a \emph{Fredholm module} (odd when no grading is given). This notion directly comes from Atiyah's paper\footnote{Atiyah, M. F. \emph{Global theory of elliptic operators}. Proc. Internat. Conf. on Functional Analysis and Related Topics (Tokyo, 1969), pp. 21-30, Univ. Tokyo Press, Tokyo, 1970.}:  \emph{Global theory of elliptic operators}.

 Using  $F$ we can define an algebra of quantized differential forms on $\cA$  as  follows. For $k\geq 0$,  let 
$$ \Omega^k (\cA) =\{  \sum a_0 [F, a_1] \cdots [F, a_k]\mid a_j\in \cA\}
$$
be the linear span of  products of an element of $\cA$ and $k$ commutators and, assuming that $\cA$ is unital and that its unit acts as the identity of $\cH$, let $d :  \Omega^k (\cA) \to \Omega^{k +1}(\cA)$  be defined by
$$ d \omega = F \omega - (-1)^k \omega F.$$
Using operator multiplication and the quantized differential $d$, one  gets a differential graded algebra.  In fact  one can check, using $F^2=1$,  that for all homogeneous forms $\omega$, $\omega_1,$ and  $\omega_2$, we have 
$$ d^2 \omega =0, \quad \quad d(\omega_1 \omega_2) = d\omega_1 \cdot \omega_2 + (-1)^{\deg \omega_1} \omega_1 d\omega_2. $$
The key fact then is that this algebraic construction gives rise  to cyclic cocycles on the algebra $\cA$.  In fact if we  define, for $n$ odd, an   $n$-cochain
on $\cA$ by
\begin{equation} \label{qcocycle}\varphi_{n} (a_0, a_1, \dots, a_{n})= \operatorname{Tr} \,(F [F,
\,a_0][F,\,
a_1]\cdots [F, \,a_{n}]), 
\end{equation}
where $\operatorname{Tr}$ denotes the operator trace, then it can be checked that $\varphi_{n}$ is a cyclic $n$-cocycle on $\cA$.   For this to make sense we need to assume that $n+1 \geq  p$  and 
$$ [F, a] \in \cL^p (\cH).$$
Here $ \cL^p (\cH)$ denotes the Schatten ideal of $p$-summable operators on $\cH$.  By definition,  $T\in \mathcal{L}^p (\mathcal{H})$
if  $|T|^p$ is a trace class operator.
This latter assumption is called the $p$-summability
assumption.   Each commutator is in $\mathcal{L}^p (\mathcal{H})$  and hence,
by H\"{o}lder's inequality for Schatten class
operators,  their product is
in fact a trace class operator as soon as $n+1\geq p$.

\medskip

One obtains cyclic cocycles of even degree when the triple $(\cA,\cH,F)$ is an  even \emph{Fredholm module}, \ie one has the additional datum of a $\Z/2$-grading $\gamma$ of the Hilbert space $\cH$ ($\gamma=\gamma^*$, $\gamma^2=1$, $\gamma$ commuting with $\cA$ and anticommuting with $F$) allowing one to use, in formula \eqref{qcocycle} for $n$ even, the graded trace 
$$
\operatorname{Tr}_s(T):=\operatorname{Tr}(\gamma T).
$$

\medskip 
 To understand the geometric and topological  relevance of \eqref{qcocycle}, let us look at a simple example. Let $S^1 = \mathbb{R}/\mathbb{Z}$ denote a circle and  $ \cA= C^{\infty} (S^1)$  be the algebra of smooth  functions on  this circle.  We can think of $\cA$ as the algebra of periodic smooth  functions  on the line $\mathbb{R}$ with period 1.   This algebra acts  on the Hilbert space $\cH=L^2 (S^1)$ as multiplication operators. The Dirac operator in this simple example is the operator 
$D = \frac{1}{i} \frac{d}{dx}$, and $(\cA, \cH, D)$ is the spectral triple that represents  our  circle and its geometry, including the fact that it has a perimeter equal to 1.  Now the operator $F$ in this example can be easily described. 
  Let $F(e_n)=e_n$ if  $n\geq 0$ and $F(e_n)=-e_n$ for $n < 0$,  where
   $e_n (x)= e^{2\pi inx}, n\in \mathbb{Z},$ denotes the standard basis of $\cH$, forming  a  spectral decomposition of 
$D$. 
   Clearly $F$ is  selfadjoint
   and $F^2=I$.  It can be checked that
$(\cH, \, F)$ is in fact $p$-summable for all $p \geq 1$ over $\cA= C^{\infty} (S^1)$. 
 Now we have the beautiful identity 
$$ \text{Tr} \, (F [F, f_0] [F, f_1])= \frac{4}{2\pi i}\, \int f_0 df_1, \quad
\text{for all} \,\, f_0, f_1 \in \cA,$$ 
which shows that the fundamental class of the circle, the right-hand side, is captured by a quantized differential form  on  the left-hand side. Now unlike the classical differential forms which vanish beyond the dimension of the manifold as a consequence of their graded commutativity, the quantized forms  exist in all dimensions and their class  in cyclic cohomology need not be trivial. The cocycles $\varphi_{n}$ and $\varphi_{n+2}$  are related by the periodicity operator $S$ of cyclic cohomology. The same holds for even  cocycles. 

\medskip 

Next let us consider a noncommutative example. This is about connectedness, that is, the topology, of a noncommutative space.  It is well known that the  circle $S^1 = \mathbb{R}/\mathbb{Z}$  is a connected topological space: we cannot decompose it into a disjoint union of two proper open subsets. This fact can be formulated in  a purely algebraic fashion by saying that in the algebra $A= C(S^1)$ there are only two {\it idempotents,}  namely  $e=0$ and $e=1$.   Let us recall that an idempotent in an algebra is an element $e$ such that $e^2= e$, and a projection is a selfadjoint idempotent.   This observation gives a purely algebraic way of thinking about connectedness of a space. Let us also note that this algebra $A$ is the group $C^*$-algebra of the  free group  with one generator, namely $\mathbb{Z}$.  Now the question is: can we generalize this connectedness to free groups on any number of generators? The answer is yes. We sketch an argument that has many of the essential elements of noncommutative geometry, especially the quantized calculus.  The main idea is to show that any projection  in the reduced group $C^*$-algebra of a free group has an integral trace, where by trace we mean the canonical trace of  the   group algebra.

\medskip 

We construct an  even Fredholm module over $A= C^*_r
\,(F_2)$, the reduced group \index{$C^{\ast}$-algebra} $C^*$-algebra of the \index{free group}  free group on two
generators. This Fredholm module is not $p$-summable for any $p$,
but by restricting it to a properly defined dense subalgebra of
$A$ (which plays the role of `smooth functions' on the underlying
noncommutative space),   we shall obtain a $1$-summable Fredholm module. 
We shall also identify the  character of this $1$-summable module.
   It is known that a group is
free if and only if it has  a free action on a tree. Let then $T$
be a tree with a free action of $F_2$,  and let $T^0$ and $T^1$
denote the sets of vertices and  1-simplices  of $T$,
respectively. Let
$$H ^+ =\ell^2
(T^0), \quad \text{and} \quad H^-= \ell^2 (T^1) \oplus \mathbb{C},$$
 and let the canonical basis of $\ell^2
(T^0)$ (resp.  $\ell^2 (T^1)$) be denoted by
  $\varepsilon_q$, $q \in T^0$ (resp. $q \in T^1$).  Fixing  a
vertex
$p \in T^0$,  we can define a one-to-one correspondence
$$\varphi: T^0 -\{p\} \to T^1$$  by
sending $q \in   T^0 -\{p\}$ to the unique 1-simplex containing
$q$ and lying between $p$ and $q$. This defines a unitary operator
$ V: H^+ \to H^-$ by
$$ V(\varepsilon_q) =
\varepsilon_{\varphi(q)} \quad  \text{if} \, \, q\neq p, \quad
\quad \text{and} \quad   V(\varepsilon_p)=(0, 1). $$ The action of
$F_2$ on $T^0$ and $T^1$ induces  representations of $ C^*_r
\,(F_2)$ on $\ell^2 (T^0)$ and   $\ell^2 (T^1)$ and on $H^-=
\ell^2 (T^1) \oplus \mathbb{C}$ by the formula $a (\xi,\,
\lambda)= (a\xi, \,0)$. Let $H= H^+\oplus H^-$ and
$$F= \left(
\begin{matrix}
0 & V^{*} \\
 V& 0
\end{matrix}
\right), \quad \quad \gamma= \left(
\begin{matrix}
1 & 0 \\
 0& -1
\end{matrix}
\right).$$

One can  check that $(H, \, F)$ is an even  Fredholm module over $A.$ 
Let
$$ \mathcal{A}= \{a \in A; \, [F, \, a] \in \mathcal{L}^1\, (H)\}.$$
 It  is a subalgebra of $A$. It is also dense in $A$
  since  it contains the  group algebra  $\mathbb{C} F_2$.    Now it can be shown that for all $a\in \cA,$
  \begin{equation}\label{fgfredmf}
   \frac{1}{2}\, \text{Tr} \,(\gamma F [F, \, a]) = \tau (a).
   \end{equation}
Moreover,  for $a=e$ a projection,  the left-hand side can be shown to be the Fredholm  index of an operator and this finishes the proof. Indeed, $\cA$ is stable under holomorphic functional calculus in $A$, so that every projection $e$ of $A$ is equivalent to a projection of $\cA$, with the same trace, which is thus an integer; and since $0\leq \tau(e)\leq 1$, this integer is $0$ or $1$, and the faithfulness of $\tau$ then gives $e=0$ or $e=1$.

\medskip

Our next goal is to define the \index{index pairing!even}  {\it index  pairing} between Fredholm modules over $A$  and
the $K$-theory of $A$. Notice that for this we don't need to assume that
the  Fredholm module is finitely summable.
We start with the even case. Let $(H, \, F,\, \gamma)$ be an even Fredholm module over an algebra
$A$ and let $e \in A$
be an idempotent. Let
$$F_e^+:  eH_0 \to eH_1$$
denote the restriction of the operator $eFe$ to the subspace $eH_0$, where $H_0$ and $H_1$ are the $+1$ and $-1$ eigenspaces of $\gamma$. It is a Fredholm operator. Now 
 for an idempotent $e\in A$  let us define a pairing
$$ \langle (H, \, F, \gamma),\, [e]\rangle: = \text{index} \,F_e^+.$$
This can then be easily extended to  an 
additive map on $K$-theory:
$$ \langle (H, \,F, \, \gamma), \, -\rangle: K_0(A) \to \mathbb{C}.$$

\medskip 

There is a similar \index{index pairing!odd} index pairing between odd Fredholm modules over
$A$ and the algebraic $K$-theory group $K_1^{\text{alg}}(A)$. Let
$(H, \, F)$ be an odd Fredholm module over $A$, where $A$ is unital and its unit acts as the identity of $H$, and let $U\in
A^{\times}$ be an invertible element in $A$. Let $P=
\frac{F+1}{2}: H \to H$ be the projection operator defined by $F$.
It can be shown that  the operator
$$ PUP: PH \to PH$$
 is a Fredholm operator.  We can thus define  the index pairing
$$ \langle (H, \,F),\, [U] \rangle: =\text{index}\,  (PUP).$$
 The resulting map
can be shown to induce a well-defined additive map
$$ \langle (H, \,F),\, - \rangle: K_1^{\text{alg}}(A) \to \mathbb{C}.$$

The fundamental result then is that, for finitely summable Fredholm modules (over a suitable dense subalgebra), the index pairing is computed by the pairing between the 
noncommutative analogues of the Chern characters in cyclic homology and cohomology.
\[
\xymatrix@R=3pc@C=3pc{
K_*(A) \ar[d]_{\text{ch}} \ar@{<->}[r]^{\text{duality}} & K^*(A) \ar[d]^{\text{ch}} \\
HC_*(A) \ar@{<->}[r]_{\text{duality}} & HC^*(A)
}
\]
This yields a general index formula which is at the root of noncommutative differential geometry.\footnote{A. Connes, Non-commutative differential geometry. Inst. Hautes Études Sci. Publ. Math. No. 62 (1985), 41-144.} 

\medskip 

The algebraic index  formulas provided by the cyclic cocycle Chern character \eqref{qcocycle} become \emph{local} in the local index formula (Connes, A.; Moscovici, H. \emph{The local index formula in noncommutative geometry}. Geom. Funct. Anal. 5 (1995), no. 2, 174-243) which now involves the natural adaptation of the Wodzicki residue to spectral triples. In turn,  the  Wodzicki residue is an extension of the {\it Dixmier trace} which gives a totally new way of integrating infinitesimals of order 1 in the new calculus. It allows one to pick the coefficient of the logarithmic divergences of a trace of an operator.
There are several key features of this way of integrating which have to be stated before one enters into any technical detail.
The first key feature is that it will allow one to separate the integration sign from the measure sign.

\medskip 

So, what we have in mind is that when you do ordinary measure theory, you are given a package which is a measure, but when you write an integral, you write $\int f(x) d \mu(x).$ 
And this is a package in the sense that the integration sign and the measure  $d\mu $ are inseparable from one another,
whereas what will happen with the Dixmier trace is that the integration sign will be defined for operators,  and the infinitesimal, which is like $dx$ for instance, will be a separate object which is itself an operator.
So, that's the first point, independence of the two ingredients.
The second  crucial aspect is that this way of integrating will by construction neglect all infinitesimals of higher order.
And by doing that, it will filter out the quantum subtleties and will allow one to perceive a classical picture out of a quantum picture.

\medskip 
In order to achieve this, the integration  functional will have to have a huge kernel, namely to vanish on operators which are of trace class, and hence be of a peculiar nature, since other compact operators can be obtained as norm limits of trace class operators, so that the integration has to be singular in order to fulfill this vanishing property.
Now the story of this functional is quite interesting in the sense that it was first conceived by Jacques Dixmier in the 1960s as a counterexample.

\medskip 
The problem that he was addressing was a problem of the uniqueness of the trace on operators in Hilbert space, and a trace can be defined by  giving its values on positive operators, and satisfies mainly the property of unitary invariance.
So what Dixmier was able to  construct was what he called the singular functional, singular for the previous reason, and in order to do that he used the amenability of solvable groups in order to pick the logarithmic divergence of what happens when you take a positive operator which is  compact of course, and you consider the sum of the first $n$ characteristic values which are the eigenvalues because the operator is positive.
And what you find out is that this trace is divergent.
A typical example is for an infinitesimal of order one because for such an infinitesimal the eigenvalues behave like 
$\frac{1}{n}$   up to a multiplicative constant so that you get the harmonic series which is divergent like a logarithm.

\medskip 

Now one has to be careful in picking the coefficient of this logarithmic divergence because the Weyl  inequalities for eigenvalues of sums of operators will relate $n$ and $2n.$
So one has to be able  to define a suitable averaging process to deal with this divergence.
Now it turns out that in most of the cases this problem does not arise because there is a very good behavior of this sum of the first $n$ eigenvalues.
However,  if one wants to have a general construction, one needs to define it in general, and when one defines it in general, one meets the problem of constructing a limiting process which is well defined for arbitrary  bounded sequences, say. 

\medskip 

Now, one might think this leads to the obstruction of the uncountable Axiom of Choice, since, in general, the use of this axiom yields non-measurable entities. In fact, this is not the case. We can bypass this hurdle thanks to the beautiful results of Gabriel Mokobodzki, who was working in potential theory in the 1970s. He constructed a limiting process---associating to every bounded sequence $x_n$ of real numbers a limit as $n$ goes to infinity---in a way that is totally remarkable: the limit of an ordinary integral is equal to the integral of the limits. 

\medskip

This is an amazing construction, made all the more fascinating because it relies on the continuum hypothesis. It proceeds by a transfinite induction over the countable ordinals, each step of which applies the Hahn-Banach theorem. While the overall process goes beyond the countable, it remains countable at each individual step, which elegantly ensures the measurability condition.

\medskip 

So once this is known one knows that in order to manipulate this limit which is involved in the construction of Dixmier,  one shouldn't worry at all because of this permutability with integrals.
Namely one can assume that there is permutability with integrals.
So in many ways  this answers the objections that one could have that this construction is using something like Zorn's  lemma or something of that level which of course would be a good criticism but which doesn't apply.
And all the more because in all the examples in which this integral is applied, there is convergence and the work that one has to do in order to prove this convergence is very profitable and in a way  this is what integration should be.
That is, it should be something which is hard to justify but which gives a result which is the expected result.

\medskip 

This is a fundamental tool.
It is  a fundamental tool which, a long time after the discovery of Dixmier, was rediscovered in a way but  considerably extended by Wodzicki  because  he was able in the context of pseudodifferential operators to  show that there is a unique trace fulfilling suitable conditions on pseudodifferential operators. Connes showed that this trace coincides, that's a simple result, with the Dixmier  trace, up to the factor $1/n$ in dimension $n$, when you apply it to operators which define infinitesimals of order one as compact operators.
The work of Wodzicki is extremely important because it shows that this way of integrating as provided by Dixmier  in fact has a potential to integrate infinitesimals which are not of order one, which are of a smaller order actually, and there were many applications of this discovery as well.

\medskip 

So, the general picture that emerges is that the Dixmier trace is, in fact, the most conceptual manner to understand how our perception of reality remains classical while the reality behind it is quantum. What we ultimately---and amazingly---perceive are the logarithmic divergences, rather than the ordinary trace of operators. It is precisely this filtering out of the quantum details that makes our world understandable and classical.

\medskip 
In the remainder of this section let us  give a brief 
review of the {\it Dixmier trace} and the {\it noncommutative integral}.
For a compact  operator $T$,  let $\mu_n(T), n=1, 2, \dots,$ denote the sequence of eigenvalues
of $|T|=(T^*T)^{\frac{1}{2}}$ written in  decreasing order and repeated according to multiplicity. The   minimax principle shows that $\mu_1 (T) = ||T||$, and in general
$$ \mu_n (T) = \text{inf} \, \,||T|_V||, \quad n\geq1,$$
where the infimum is over the set of subspaces of codimension $n-1$, and
$T|_V$ denotes  the restriction of $T$ to the subspace $V$.
The natural domain of the Dixmier trace is the set of  operators
$$\mathcal{L}^{1,\infty } (\mathcal{H}):= \{T \in
\mathcal{K}(\mathcal{H}); \, \sum_1^N \mu_n (T)=O \,(\log N )\}.$$
A typical example is when $\mu_n(T) = O (\frac{1}{n})$. Notice that trace class operators are automatically in $\mathcal{L}^{1,\infty} (\mathcal{H})$.
The Dixmier trace of a positive operator $T \in \mathcal{L}^{1,\infty}
(\mathcal{H})$
  measures the {\it logarithmic divergence} of
its ordinary trace. More precisely,  we are interested in  taking some kind
of limit of the bounded sequence
$$\sigma_N (T)= \frac{\sum_1^N \mu_n(T)}{\log N}$$
as $N\to \infty$.
The problem of course is that, while by our assumption the sequence is bounded,  the usual limit may
not exist and must be replaced by a carefully chosen `generalized
limit'.

To this end, let $\text{Trace}_{\Lambda} (T), \Lambda \in [1, \infty)$,  be
the piecewise affine interpolation of the partial trace function
$\text{Trace}_{N} (T) =\sum_1^N \mu_n (T)$.  Recall that a state on a  unital $C^*$-algebra
is a positive linear functional taking the value 1 at the unit. Let
$\omega : C_b[e, \infty) \to \mathbb{C}$ be a state on the algebra of bounded continuous functions
on  $[e, \infty)$ such that $\omega (f)=0$ for all $f$ vanishing at $\infty$. Now, using $\omega$,  the
Dixmier trace of a positive operator $T \in \mathcal{L}^{1,\infty}
(\mathcal{H})$ is defined as
$$ \text{Tr}_{\omega}(T): = \omega (\tau_{\Lambda} (T)),$$
where
$$\tau_{\Lambda} (T)=  \frac{1}{\text{log} \, \Lambda} \int_e^{\Lambda} \frac{ \text{Trace}_{r} (T)}{\text{log}\,r}\frac{dr}{r}$$
 is the  Ces\`{a}ro mean  of the function $\frac{ \text{Trace}_{r} (T)}{\log r}$
 over the multiplicative group $\mathbb{R}^*_+$. One then extends
 $\text{Tr}_{\omega}$ to all of $\mathcal{L}^{1,\infty}
(\mathcal{H})$ by linearity.

\medskip 

The resulting linear functional  $\text{Tr}_{\omega}$ is a
  positive trace on $\mathcal{L}^{1,\infty} (\mathcal{H})$.  It is easy to see from its definition
  that if  $T$ actually
  happens to be a trace class operator then $\text{Tr}_{\omega}(T)=0$
  for all $\omega$, i.e., the Dixmier trace is invariant under 
  perturbations by trace class operators. This is a very useful property and  makes $\text{Tr}_{\omega}$ a  flexible
  tool in computations.
   The Dixmier trace,   $\text{Tr}_{\omega}$,  in general depends on the
limiting procedure $\omega$;    however,  for the class of positive operators
$T$  for which   $\lim_{\Lambda \to \infty}\,  \tau_{\Lambda}(T) $
exists, it  is  independent of the choice of $\omega$ and is equal to
$\lim_{\Lambda \to \infty} \tau_{\Lambda}(T)$.  For example, 
consider the operator \( T = (\Delta)^{-n/2} \) on \( L^2(M) \) for a compact Riemannian manifold \( M \) of dimension \( n \), where $\Delta$ is the scalar Laplacian. The Dixmier trace of \( T \) relates to the volume of \( M \) by:
\[
\operatorname{Tr}_\omega((\Delta)^{-n/2}) = \frac{\operatorname{Vol}(M)}{(4\pi)^{n/2} \Gamma(n/2+1)}.
\]

One of the first results about the Dixmier trace\footnote{Connes, A. (1988). The action functional in non-commutative geometry. Communications in Mathematical Physics, 117(4), 673-683.} is that if
$M$ is a closed  $n$-dimensional manifold,  $E$ is a smooth vector bundle on  $M$, $P$
is a  classical pseudodifferential
operator of order $-n$  acting between $L^2$-sections of $E$, and $\mathcal{H} = L^2 (M, E),$ then
$P\in \mathcal{L}^{1,\infty} (\mathcal{H})$   and, for any choice of
$\omega$,
$$\text{Tr}_{\omega} (P)= n^{-1}
\text{Res} (P).$$ Here Res denotes Wodzicki's  noncommutative residue.\endnote{
The Wodzicki residue is a powerful concept in noncommutative geometry, particularly in the analysis of pseudodifferential operators on smooth manifolds. It provides a trace-like functional, unique up to a constant multiple, on the algebra of classical pseudodifferential operators of integer order, filling an essential gap left by the absence of a trace on general pseudodifferential operators.
Let \( M \) be a closed \( n \)-dimensional smooth manifold and \( P \) a classical pseudodifferential operator of order \( m \) acting on a smooth vector bundle \( E \) over \( M \). The symbol of \( P \), denoted \( \sigma(P)(x, \xi) \), is, in local coordinates, a smooth function on the cotangent bundle \( T^*M \) with values in \( \mathrm{End}(E) \). For classical pseudodifferential operators, the symbol admits an asymptotic expansion:
\[
\sigma(P)(x, \xi) \sim \sum_{k=0}^\infty \sigma_{m-k}(x, \xi),
\]
where \( \sigma_{m-k}(x, \xi) \) are homogeneous  functions of \( \xi \) of degree \( m- k \). 
The \emph{Wodzicki residue} of a classical pseudodifferential operator \( P \) of integer order acting on a smooth vector bundle over a compact \( n \)-dimensional manifold \( M \) is given by the local expression (it vanishes below order \(-n\)):
\[
\mathrm{Res}(P) = \frac{1}{(2\pi)^n} \int_{T_1^* M} \mathrm{tr}\left( \sigma_{-n}(x, \xi) \right) \, d\mu(x, \xi),
\]
where:
\begin{itemize}
    \item \( T_1^* M \) is the \emph{cosphere bundle} (i.e., the unit cotangent bundle of \( M \) with respect to some Riemannian metric),
    \item \( \sigma_{-n}(x, \xi) \) denotes the homogeneous component of the full symbol of \( P \) of degree \( -n \),
    \item \( \mathrm{tr} \) is the fiberwise trace on the endomorphism bundle,
    \item \( d\mu(x, \xi) \) is the natural measure on \( T_1^* M \) induced by the Riemannian volume on \( M \) and the standard volume on the unit sphere in the cotangent fibers.
\end{itemize}

This local expression emphasizes that the Wodzicki residue captures information about the singularity structure of the operator and plays a fundamental role in noncommutative geometry as the trace, unique up to a constant multiple, on the algebra of classical pseudodifferential operators of integer order.
Some of the key properties of the Wodzicki residue are:

\begin{itemize}
    \item {\it Uniqueness:} On a connected manifold of dimension at least 2, the Wodzicki residue is the trace, unique up to a constant multiple, 
 on the algebra of classical pseudodifferential operators.
    \item {\it Trace property:} For any two pseudodifferential operators \( P \) and \( Q \),
    \[
    \operatorname{Res}([P, Q]) = 0.
    \]
\end{itemize}
The Wodzicki residue and the Dixmier trace are deeply connected. While the Dixmier trace applies to compact operators, the Wodzicki residue provides a framework for extending trace-like notions to pseudodifferential operators. For a compact Riemannian manifold \( M \), Connes showed that for certain pseudodifferential operators \( P \) of order \(-n\), the Dixmier trace of \( P \) coincides with a constant multiple of the Wodzicki residue:
\[
\operatorname{Tr}_\omega(P) = c_n \operatorname{Res}(P),
\]
where \( c_n \) is a dimension-dependent constant. To give an example, let 
 \( M \) be the \( n \)-dimensional torus \( \mathbb{T}^n \), and let \( P = \Delta^{-n/2} \), where \( \Delta \) is the Laplace operator. The symbol of \( P \) is:
\[
\sigma(P)(\xi) = |\xi|^{-n}.
\]
The Wodzicki residue is:
\[
\operatorname{Res}(P) =  \frac{1}{(2\pi)^n} \int_{\mathbb{T}^n} \int_{|\xi|=1} |\xi|^{-n} \, d\xi \, dx.
\]
Using the spherical symmetry of \( |\xi|^{-n} \), this simplifies to:
\[
\operatorname{Res}(P) = \frac{1}{(2\pi)^n} \text{Vol}(\mathbb{T}^n) \cdot \text{Vol} (S^{n-1}).
\]}
For example, if $D$ is an elliptic  first-order differential
operator,  $|D|^{-n}$ is a pseudodifferential operator of order $-n$ and,
for any classical pseudodifferential operator $a$ of order 0 (a smooth function, for instance), the Dixmier trace
$\text{Tr}_{\omega} (a |D|^{-n})$ is independent of the choice of $\omega$.

\medskip

As an  example, consider \(\mathbb{T}^2\), the 2-dimensional torus. Let \(P = \Delta^{-1}\), where \(
\Delta = -\partial_x^2 - \partial_y^2\). The symbol of \(\Delta\) is:
\[
\sigma_{\Delta}(x, y, \xi_1, \xi_2) = \xi_1^2 + \xi_2^2 = |\xi|^2.
\]
Then the symbol of \(\Delta^{-1}\) is:
\[
\sigma_{\Delta^{-1}}(x, y, \xi_1, \xi_2) = \frac{1}{|\xi|^2},
\]
which is  homogeneous  of degree \(-2\).
By definition (see the endnote on the Wodzicki residue), the Wodzicki residue of \(\Delta^{-1}\) on \(\mathbb{T}^2\) is:
\[
\mathrm{Res}(\Delta^{-1}) = \frac{1}{(2\pi)^2} \int_{\mathbb{T}^2} \int_{S^1} \frac{1}{|\xi|^2}\, d\xi\, dxdy.
\]
On the unit circle ${S}^1$,  we have \(|\xi| = 1\), so:
\[
\int_{S^1} \frac{1}{|\xi|^2} d\xi = \int_{S^1} 1\, d\xi = 2\pi.
\]
And since \(\mathrm{Vol}(\mathbb{T}^2) = 1\), we get:
\[
\mathrm{Res}(\Delta^{-1}) = \frac{1}{(2\pi)^2} (2\pi)(1) = \frac{1}{2\pi}.
\]
This explicit computation illustrates Connes's trace theorem: with \(n=2\), the formula above for the Dixmier trace of \(\Delta^{-n/2}\) gives
\[
\operatorname{Tr}_\omega(\Delta^{-1}) = \frac{1}{4\pi} = \frac{1}{2}\,\mathrm{Res}(\Delta^{-1}).
\]
The following dictionary  summarizes the necessary changes  in  the transition from the  classical calculus to the quantized calculus.

\begin{center}
% Colored version of the dictionary; the entries are unchanged.
\definecolor{dicthead}{rgb}{0.13,0.24,0.42}
\definecolor{dictclassical}{rgb}{0.99,0.95,0.86}
\definecolor{dictquantum}{rgb}{0.87,0.93,0.99}
\setlength{\tabcolsep}{16pt}
\setlength{\arrayrulewidth}{1.2pt}
\arrayrulecolor{white}
\begin{tabular}{>{\columncolor{dictclassical}}c>{\columncolor{dictquantum}}c}
\rowcolor{dicthead} &  \\
\rowcolor{dicthead}{\bf \color{white} Classical }& {\bf \color{white} Quantum}
\\
\rowcolor{dicthead}&\\
\hline &  \\
 Space $X$ & Algebra  $\mathcal{A}$
\\
&\\
\hline &  \\
 Real variable & Selfadjoint  \\
$x^\mu$ & operator  $H$\\
&\\
\hline &  \\
 Infinitesimal &  Compact  \\
 $dx$ & operator $T$ \\
&\\ \hline &  \\
 Integral of  & $     \int\!\!\!\!\!\!  \stackrel{-}{}  T   =$ coefficient of \\
 infinitesimal & $\log(\Lambda)$ in $\text{Trace}_\Lambda$($T$)\\
&\\ \hline & \\
 Line element  & $D^{-1}=$ fermion \\
$\sqrt{g_{\mu\nu}\,dx^\mu dx^\nu}$& propagator \\
  &\\ \hline
\hline &  \\
 Infinitesimal of &  Operator $T$ \\
 order $\alpha$ & with $\mu_n(T)=O(n^{-\alpha})$ \\
&\\ \hline &  \\
Differential & $ d T:=[F,T]$ \\
of variable & $F=F^*, \ F^2=1$ \\
&\\ \hline &  \\
Differential &  Quantum $k$-forms\\
$k$-forms & $\Omega^k \mathcal{A} =\{\sum f_0\, d f_1\ldots  d f_k\}$ \\
  &\\ \hline
\end{tabular}
\arrayrulecolor{black}

\end{center}

% But let's get back to our subject: the notion of variability and its link with quantum.

 \newpage
\theendnotes
\setcounter{endnote}{0}

\chapter{Spectral shapes}

\label{SpectralShapes}

In this chapter, we shift our focus  to geometry and,  in particular, to metric structure. Our goal is to address a fundamental question: how can one formulate, in noncommutative terms, the notion of a line element in the sense of Riemannian geometry? In other words, how can one encode the concept of distance and metric geometry in the framework of noncommutative spaces?
The surprising and beautiful answer lies in the interplay between spectral geometry and noncommutative $K$-homology. As we shall see, it is through the Dirac operator that the metric data of a space, commutative or noncommutative, is encoded. This leads naturally to the notion of the spectral shape encoded by a spectral triple, which serves as the central object unifying geometry, topology, and analysis in the noncommutative setting.

\medskip

The quest for a unified description of fundamental physics is hindered by a profound conceptual dichotomy. On the one hand, general relativity describes gravity as the dynamics of spacetime geometry, modeled by a continuous Riemannian manifold, in the Euclidean signature this book works in. On the other hand, the Standard Model of particle physics is governed by internal gauge symmetries and quantum fields operating on this spacetime. To unify these two pillars, one must find a common mathematical language. The central premise of this chapter is that this unification is achieved not by modifying the physical theories, but by profoundly expanding our mathematical concept of geometry itself. 

\medskip

The first step in this paradigm shift is to understand why noncommuting coordinates are essential for physics. While ordinary commuting coordinates can describe the macroscopic curvature of spacetime, they are entirely blind to the internal gauge degrees of freedom of particle physics. We will explain how passing to a noncommutative algebra of coordinates naturally generates the gauge theories of the Standard Model. In this framework, gauge bosons and the Higgs field are no longer external additions to the spacetime fabric; they arise as the inner fluctuations of the metric of a noncommutative space. 

\medskip

Before exploring this noncommutative frontier, we must first demonstrate how ordinary Riemannian geometry can be entirely encoded in a spectral manner. We will show that the geometric data of a manifold can be faithfully translated into the language of operators on a Hilbert space via the formalism of \emph{spectral triples}. Remarkably, applying a simple, purely spectral  function, called the {\it spectral action}, to the Dirac operator recovers, as the second term of its asymptotic expansion, the Einstein-Hilbert action of general relativity. 

\medskip

With this foundation, we introduce the general notion of a \emph{spectral shape}. A spectral shape liberates geometry from the classical notion of a ``space of points.'' Instead, the geometry emerges dynamically from the spectrum of the Dirac operator and the relative position of two  von Neumann algebras: the spatial algebra of coordinates and the spectral algebra of the Dirac operator. The ``points'' of the geometric space are not fundamental entities, but rather correlation matrices that encode the pointwise scalar products between the eigenfunctions of the Dirac operator at various frequencies. A spectral shape is thus the intrinsic, invariant structure formed by these quantum correlations.

\medskip

Having defined spectral shapes, the main goal of the chapter is to apply this concept to the real world. We will describe the particle content and gauge structure of the Standard Model, and then demonstrate how this intricate phenomenological Lagrangian can be understood geometrically. By modeling spacetime as the product of an ordinary four-dimensional continuum and a finite noncommutative space, the Standard Model reveals itself as the ``fine structure'' of spacetime. The full Lagrangian of nature, namely gravity coupled to the Standard Model,  is then recovered simply as ``pure gravity'' (the spectral action) evaluated on this extended noncommutative geometry.

\medskip

While this ``bottom-up'' approach successfully retrofits the Standard Model into a geometric framework, it begs a deeper question: is there a fundamental mathematical principle that dictates this specific finite noncommutative space? We will answer this by presenting a ``top-down'' derivation. We will explain how the  algebraic structure of the Standard Model emerges inevitably from the \emph{higher Heisenberg relation},  a fundamental algebraic constraint governing the commutator between the Dirac operator (momentum) and the Feynman slash of the coordinates (space).

\medskip

Finally, we will explore the deep physical implications of this spectral paradigm for the quantum regime. We will discuss the profound link between the spectral action and thermodynamics, interpreting the spectral action as an entropy of the geometric space. We then turn to the concept of \emph{truncated geometry}, where the spectral geometry is restricted to a finite number of modes. We conclude by discussing how this truncation provides a finite, non-perturbative framework, still under construction, for quantum gravity, offering a glimpse into the discrete, spectral nature of spacetime at the Planck scale.

\section{The role of noncommuting coordinates}

Let us consider why it might be essential to model spacetime in a noncommutative manner, or at least interpret it through a noncommutative framework. The primary rationale behind this approach is deeply rooted in experimental findings, as detailed in the book \textit{Inward Bound: Of Matter and Forces in the Physical World} by Abraham Pais. These findings underscore that, beyond electromagnetism, nature's fundamental forces stronger than gravitation  are effectively described by gauge theories.
To illustrate, let us examine a basic gauge theory with the gauge group \( SU(n) \) for some integer \( n \). For instance, the strong nuclear force is governed by such a theory with \( n = 3 \). At first glance, these theories introduce noncommutative groups but do not directly imply a need to consider noncommutative spaces. Instead, the reason for considering noncommutative spaces is far more profound: when gauge theories are combined with gravity, a much bigger symmetry group emerges, which is a combination of two distinct types of symmetry groups.

\medskip

On the one hand, we have the \textit{invariance group of gravity}, which corresponds to the group of diffeomorphisms of spacetime. On the other hand, we encounter another infinite-dimensional group, one that consists of maps from the spacetime manifold into the small gauge group, such as \( SU(n) \). These two groups combine to form a larger symmetry group via a \textit{semi-direct product}. In this combined structure, the gauge transformations of the second kind (the mappings from spacetime into \( SU(n) \)) form a normal subgroup, while diffeomorphisms act on this group by variable substitution.

\medskip

The \textit{Kaluza-Klein theory}, an approach supported by Einstein later in his life, attempts to explain additional forces, such as gauge interactions, by considering higher-dimensional spaces. Here, gauge transformations arise as additional symmetry elements, coming from diffeomorphisms of the higher-dimensional space, as one projects it onto lower dimensions. This idea is well regarded among physicists, but the diffeomorphisms of the higher-dimensional space never have the above semi-direct product structure, as follows from the mathematical theory of diffeomorphisms of higher-dimensional manifolds.

\medskip

From a mathematical perspective, our task is to overcome this difficulty in the simplest terms possible. It can be shown that for smooth functions on a standard manifold, the $*$-automorphisms of the algebra correspond precisely to diffeomorphisms.
This leads to the natural idea of replacing the commutative algebra of complex-valued functions on spacetime with the algebra of \( n \times n \) matrices over this algebra. The reasoning behind this is illuminating: when we transition to matrix-valued functions, commutativity is lost, introducing natural \textit{inner automorphisms}, namely transformations achieved by conjugating elements by unitary matrices within this algebra.

\medskip

Examining the group of automorphisms of this new algebra reveals a structure that includes a natural normal subgroup, which can locally be interpreted as a group of maps from spacetime to the gauge group \( SU(n) \). Consequently, the algebra itself naturally encodes the normal subgroup in the group of automorphisms. 

\medskip

Thus, when we consider the algebra of matrix-valued smooth functions, these two groups combine exactly as physics suggests. This demonstrates the immense utility of simply extending the algebra of functions to matrix algebras, rather than increasing the dimensionality of space, as in the Kaluza-Klein model. Moreover, when working with smooth manifolds and vector bundles, the first operation is often to replace the function algebra with matrix-valued functions. This replacement is, therefore, not artificial but rather a foundational step.

\medskip

The conclusion drawn from these insights is clear: physics suggests we should move away from higher-dimensional spaces in Kaluza-Klein theory and instead consider variants of the function algebra on spacetime, with matrix algebras being the simplest. This represents the first fundamental step.

\medskip

A key observation in the context of the  spectral action is that, if we regard the spectral action as an abstract formulation of gravity, replacing the algebra of functions with matrix algebras leads to a situation where pure gravity on this extended space results in a blend of ordinary gravity and Yang-Mills theory. The corresponding group acts as an additional symmetry group.
This result is striking, as it shows that by simply moving from a commutative algebra to a slightly noncommutative one (matrix-valued functions), we achieve a model that aligns more closely with known physics, encompassing not only pure gravity but also gravity minimally coupled with Yang-Mills theory.

\medskip

We now turn to an explanation of how the Higgs field arises naturally from the new geometric perspective provided by noncommutative geometry. One of the essential features of the concept of \textit{spectral shape} is that it does not assume the space to be connected in the usual sense. Instead, it treats spaces with discrete components in the same manner as connected spaces. A simple example of such a discrete component is a two-point space. The first refinement of the concept of space, then, is to consider the product of an ordinary manifold with this two-point space.

\medskip 

To visualize this, imagine that each point in the space has an associated ``double-sided" structure, like a two-dimensional piece of paper with an upper and a lower side. Crossing the space with a two-point space means that both sides of this sheet are considered separately.
When working with such a space, a new ingredient arises from the discrete component, specifically from the two-point space. This ingredient is introduced in a natural way through the framework of noncommutative geometry and can be explained quite intuitively. The reason lies in the way we differentiate functions on this extended space.

\medskip

For example, if we take a function defined on this two-layered space, we can differentiate it in the usual sense, as we would on an ordinary manifold, treating it as a function on each layer (upper and lower sides). However, in addition to these two standard differentiations, we have a new type of differentiation: the finite difference between the function’s value on the upper layer and its value on the lower layer at the same point.
These differentiation operations produce physical fields. The two standard differentiations on the upper and lower layers yield \textit{spin-1 fields}, as they transform under rotations in the usual way. In contrast, the finite difference between the two layers is rotation-invariant, producing a \textit{spin-0 field}. This distinction in field behavior was one of the early insights motivating the search for a finer structure of space, embodied by the spectral shape  concept in noncommutative geometry.

\medskip

When this structure is analyzed precisely, it naturally generates a new scalar (spin-0) field. Calculating the Yang-Mills action for this field yields exactly the quartic self-interaction term characteristic of the Higgs field. In other words, the Higgs field, or more accurately the Brout-Englert-Higgs field, emerges as an inherent feature of this finer structure of space, combining continuous and discrete components in a spectral shape framework.

\medskip 

Another profound connection between the inner workings of the Standard Model and spectral geometry arises with the \textit{Yukawa couplings} in the Standard Model Lagrangian. At first glance, these couplings might seem arbitrary, yet they play a crucial role in providing masses to elementary fermions, such as quarks. From the perspective of spectral shapes, these couplings reveal a deeper meaning: they correspond to the matrix entries of the Dirac operator on the discrete space, representing the refined structure of space that accommodates the weak and strong forces beyond electromagnetism.

\medskip

Thus, the framework includes not only an algebra that encodes new fields (like gauge fields and the Higgs field) but also a Dirac operator that captures the geometry of this finite discrete space. This discrete space, when combined with the continuous space, provides a geometric model of spacetime that accounts for the Standard Model.

\medskip

Interestingly, properties of the Dirac operator, particularly in conjunction with charge conjugation, align precisely with the role of Yukawa couplings. In fact, these Yukawa terms arise naturally as part of the product of spectral shapes, where the Dirac operators of the continuous and discrete spaces must be combined in a nuanced manner. Instead of simply summing or taking a tensor product of these operators, one must ensure they \textit{anticommute}, a requirement met by using the chirality of the Dirac operator on the four-dimensional manifold.

\medskip

The resulting Dirac propagator for this combined spectral shape structure effectively encodes a line element that reflects the fundamental forces of nature, reminiscent of Riemann's vision of capturing physical forces within a comprehensive mathematical framework. This new perspective suggests that the spectral geometry approach can seamlessly integrate gravity with gauge fields, providing a unified understanding of the underlying structure of spacetime.

\medskip

The interplay between noncommutative geometry, or more broadly, the paradigm of spectral shapes, and the Standard Model has evolved through several significant interactions with experimental physics. In 1996, a model based on the \textit{spectral action} was formulated\endnote{A.~Chamseddine, A.~Connes, {\em  The Spectral
Action Principle}, Comm. Math. Phys. Vol. 186 (1997), 731--750.
}, aligning with the Standard Model's structure but, like the Standard Model in its initial form, predicting massless neutrinos.

\medskip 

However, in 1998, the Super-Kamiokande experiment provided evidence of neutrino oscillations, indicating that neutrinos do, in fact, possess mass. This discovery implied that the spectral action model, which had successfully described the Standard Model through a spectral shape, was inconsistent with these experimental findings, as it suggested that neutrinos were massless and, hence, incapable of oscillating between generations. Physicists modified the Standard Model to incorporate these results, but the model within noncommutative geometry remained at an impasse due to this inconsistency.

\medskip 

The turning point came in 2006, when Connes, Chamseddine, and Marcolli revisited the model\endnote{A.~Chamseddine, A.~Connes, M.~Marcolli,
{\em Gravity and the standard model with neutrino mixing},
Adv. Theor. Math. Phys. 11 (2007), 991-1089, hep-th/0610241.\newline
A.~Connes, {\em Noncommutative geometry and the standard model with neutrino mixing}, JHEP 0611 (2006) 081, hep-th/0608226.\newline
J.~W.~Barrett, {\em Lorentzian version of the noncommutative geometry of the standard model of particle physics}, J. Math. Phys. 48 (2007) 012303, hep-th/0608221.} to establish a detailed proof of its agreement with the earlier form of the Standard Model. This process uncovered an implicit assumption: the $KO$-dimension of the discrete space, representing the fine structure of spacetime, had been assumed to be zero. However, $KO$-dimension, due to the periodicity of Clifford algebras, is only defined modulo 8, following an 8-fold periodicity inherent in the theory of $KO$-homology.

\medskip 

Recognizing this, Connes proposed, in a paper of his own, an innovative approach by setting the $KO$-dimension of the finite space to 6 modulo 8, rather than adhering to the metric dimension’s zero value, as J.~W.~Barrett did independently at the same time. This choice yielded surprising results: the modified $KO$-dimension allowed for neutrino masses and naturally introduced a corresponding mixing matrix.

\medskip 

With this new setup, they computed the Lagrangian derived from the spectral action. The result was a breakthrough: the Lagrangian spontaneously produced the \textit{seesaw mechanism}, an essential element physicists had previously introduced to assign small masses to neutrinos. This unexpected emergence of the seesaw mechanism in a purely mathematical framework was a significant milestone, inspiring further investigation.

\medskip 
In 2006, based on the success of the modified model, several papers detailed these computations. The next bold step was to attempt a prediction of the Higgs boson mass. Following the common approach in physics of unifying forces, they applied the idea that the Standard Model should remain valid, with no new physics, up to the unification scale, where the spectral action fixes its couplings. This led to a predicted Higgs mass of approximately 170 GeV. Unfortunately, this prediction was later invalidated by experiments around 2008, which excluded a mass near 170 GeV; the Higgs mass was measured in 2012 to be about 125 GeV.

\medskip 

Thus, the interplay between the noncommutative geometry model and experimental physics faced another challenge. However, the situation took a favorable turn in 2012. Ali Chamseddine observed new developments in the physics literature, where three independent research groups proposed a way to reconcile the low Higgs mass (125 GeV) with Standard Model stability at high energies. They introduced a new scalar field with specific properties: it would have a quartic self-interaction, interact with the Higgs field through a quartic coupling, possess no coupling with gauge fields, and exhibit the required renormalization properties to maintain stability.

\medskip 

This discovery aligned remarkably well with the spectral action model. The new scalar field had already appeared in the theoretical model\endnote{A.~Chamseddine and A.~Connes,
\emph{Noncommutative Geometry as a Framework for Unification of all Fundamental Interactions including Gravity. Part I}.
 Fortsch. Phys. 58 (2010) 553.} by Chamseddine and Connes in 2010, where it had been assigned a vacuum value. When Chamseddine revisited the model in light of these findings, it became apparent\endnote{A.~Chamseddine and A.~Connes,
 \emph{Resilience of the Spectral Standard Model}, JHEP,
1209 (2012) 104.} that the scalar field in the spectral action framework had precisely the characteristics outlined by the physicists: it had a quartic self-coupling, an appropriate interaction with the Higgs field, and no coupling with gauge fields.

\medskip 

The model's agreement with these independently derived conditions underscored the coherence of spectral shapes in capturing fundamental physical structures. Notably, one of the groups even suggested that such scalar fields might be related to dark matter. By 2012, this unexpected convergence of theory and experiment restored the consistency of the noncommutative geometry model with the measured Higgs mass, providing a satisfying resolution to previous challenges and strengthening the conceptual link between the Higgs mechanism and the fine structure of spacetime.

\medskip

This alignment of noncommutative geometry with experimental findings in particle physics highlights the model’s power not only to encompass known elements of the Standard Model but also to suggest new avenues of understanding, such as a way to reconcile high-energy unification with low-mass phenomenology.

\medskip

The first step in exploring the profound implications of noncommutative geometry is relatively straightforward. However, there exists a second much deeper step of remarkable significance. Physicists are accustomed to working within a framework that maintains a balance between position and momentum. Momentum, one side of this balance, is beautifully encapsulated by the Dirac operator, which elegantly combines all four momenta into a single entity, mirroring the approach introduced by Hamilton, who represented four real numbers as a quaternion.

\medskip

Physicists often expect symmetry between position and momentum, as exemplified by the Heisenberg commutation relations. Hence, the next step—driven by both mathematical elegance and physical intuition—is to extend this symmetry to the coordinates themselves, consolidating them into a single object, one that functions similarly to the combined representation of momenta. This approach stems from the inherent power of noncommutativity, which permits a highly efficient encoding of information by constraining the order of data, akin to the way the information content of a word increases when its letters cannot be reordered.

\medskip

This concept becomes clearer when considering, for example, a 2-sphere. Algebraically, it is simpler to handle matrices of functions on the 2-sphere than the functions themselves. Specifically, the \( 2 \times 2 \) matrix algebra of functions on the 2-sphere can be interpreted as the free product of ordinary \( 2 \times 2 \) matrices by a punctuation symbol.

\medskip

Building on this insight, one can generalize this approach to 4-manifolds. Instead of directly describing the algebra of functions on a 4-manifold, we use a variant such as matrices of functions with a structure enhanced by noncommutativity through the introduction of the Clifford algebra, a fundamental component of the Dirac operator.

\medskip 

The guiding principle here is the search for a commutation relation that involves the Dirac operator alongside what one might call the \textit{Feynman slash of coordinates}. This single entity encapsulates coordinate information, with a commutation relation that imposes non-trivial constraints. This relationship echoes the structure of the Heisenberg commutation relations, but its representation in Hilbert space is substantially more complex, holding the system together with a distinct form of coherence.

\medskip

Initially, this search was motivated purely by geometric considerations, without any immediate connection to physical forces. The inspiration  came  from the structure of the 2-sphere, where \( 2 \times 2 \) matrices of functions could be replaced by elements of the Clifford algebra, with the punctuation symbol encoding essential information about coordinates.

\medskip

In four dimensions, the commutation relation that emerged was developed by Chamseddine, Connes and V.~Mukhanov\endnote{A.~Chamseddine, A.~Connes and V.~Mukhanov,
\emph{Geometry and the Quantum: Basics}, JHEP 12 (2014) 098.}. Through the intricate properties of the commutant and the specifics of Clifford algebras in dimension four, two finite-dimensional algebras appeared: the \( 2 \times 2 \) matrices of quaternions and the \( 4 \times 4 \) matrices of complex numbers. These are exactly the algebraic constituents of the Standard Model.

\medskip

This coincidence between the algebraic framework of noncommutativity and physical structure provides a powerful hint that the inherent variability in metric choice in general relativity and the structure of spacetime might be effectively encoded using these Clifford algebras, structured as a free product with the punctuation symbol.

\medskip 

The Dirac operator serves as a quantization of the fundamental class of the manifold, defining the fundamental class in Poincar\'e duality and establishing a \( K \)-homology class for the manifold. The punctuation symbol, represented as the Feynman slash of coordinates, fulfills the dual role by quantizing the \( K \)-theory class, specifically the pullback of the Bott class of the sphere $S^4$. This setup reinstates the symmetry between \( K \)-homology and \( K \)-theory, enhancing both topological and metric levels in this framework.

\medskip

At the topological level, this  structure provides an elegant foundation for both \( K \)-homology and \( K \)-theory, while at the metric level, the Dirac operator and Hilbert space representations create a viable model for the variability of physical forces. 

\medskip

Moreover, due to the integrality of the pairing between  \( K \)-homology and \( K \)-theory, the volume of the space becomes quantized and thus so does  the huge cosmological term leading the spectral action. This eliminates the presence of this term in the local fluctuations of the action and thus removes the nuisance created by the cosmological term.

\medskip 

This framework also yields insights into the Standard Model, particularly in the Yukawa coupling, where the Dirac operator encodes degrees of freedom derived from the finite space coupled with ordinary space. Observing the Yukawa coupling matrix reveals an enriched structure of the inverse line element, aligning with Riemann's vision of physical forces manifesting as fine-scale modifications of spacetime geometry.

\medskip

Ultimately, these findings suggest that noncommutative geometry allows for a highly efficient encoding of gravity and matter interactions, bridging the gap between topological invariants and the structure of spacetime. By embracing higher commutation relations within algebras, rather than merely group representations, this framework not only accommodates the variability needed to model gravitational and matter interactions but also lays the groundwork for a coherent understanding of forces within a unified geometric context.

\section{Evolution of the unit of length towards its spectral definition}

The transition from a Riemannian perspective of geometry to a spectral one marks a profound evolution in the understanding of geometrical concepts. Before describing this shift with mathematical precision, we first explain how a similar transition occurred in the metric system by examining the historical development of the unit of length.

\medskip

Around the time of the French Revolution, significant efforts were made to establish a consistent and unified measurement system across France. Various methods were proposed for defining the meter. One approach suggested defining it as the length of a pendulum that swings with a half-period of one second. Another method proposed defining the meter as one ten-millionth of the quarter-circumference of the Earth’s meridian.

\medskip

Ultimately, on the recommendation of a commission of the Academy of Sciences and the decree of Louis XVI, the meter was defined such that the Earth’s meridional circumference would equal $40 \times 10^6$ meters. This decision necessitated precise calculations, beginning with astronomical observations to determine angles, which were then used to measure a manageable segment of the meridian, from which the whole quarter meridian was extrapolated.

\medskip 

In 1792, a specialized team was dispatched to precisely measure the distance between Dunkirk in the north of France and Barcelona in Spain. This meticulous survey helped set the value of the meter. The map below illustrates the geographical extent of the survey. 

% Insert map figure here
% \begin{figure}[h]
%     \centering
%     \includegraphics[width=0.8\textwidth]{map_filename}
%     \caption{Geographical extents of the Dunkirk-Barcelona meridian survey.}
% \end{figure}

  \begin{figure}[H]
\begin{center}
\includegraphics[scale=0.8]{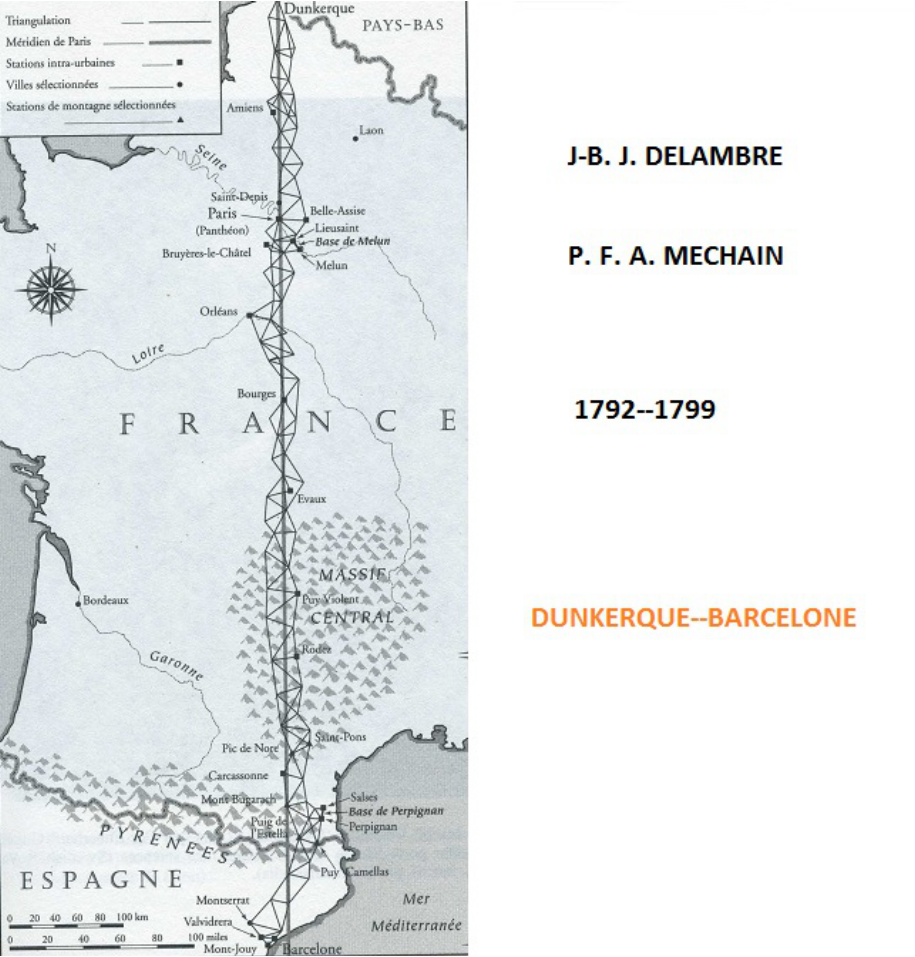}
\end{center}
\caption{The Dunkirk-Barcelona survey of 1792-1799.}
\end{figure}

\medskip

This measurement\endnote{We refer to the book \textit{The Measure of All Things: The Seven-Year Odyssey and Hidden Error That Transformed the World} by Ken Alder for a very interesting and detailed account of the story of the measurement performed by Delambre and M\'{e}chain.} led to the physical embodiment of the unit of length as a platinum bar, the M\`etre des Archives of 1799, whose platinum-iridium successor of 1889 is kept at the Pavillon de Breteuil near Paris---an image familiar from school textbooks defining the meter.

  \begin{figure}[H]
\begin{center}
\includegraphics[scale=0.2]{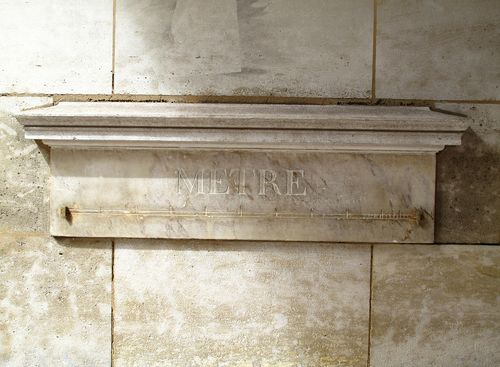}
\end{center}
\caption{A copy of the ``provisional" meter installed in 1796–1797,  set  into  the wall of a building at 36 rue de Vaugirard, Paris.}
\end{figure}

However, physicists recognized problems with this definition of the unit of length. Not only was it impractical for tasks like transmitting its definition to distant places, but more pragmatically, the prototype did not define the meter with the accuracy that metrology required, and a natural, indestructible standard was wanted. 

\medskip

In fact, it became clear that relying on a physical object as a standard of measurement had several drawbacks:
\begin{itemize}
    \item \emph{Environmental influence:} Factors such as temperature, air pressure, and humidity could affect the metal's length.
    \item \emph{Physical damage:} Wear and tear from handling and measuring could lead to physical alterations.
    \item \emph{Inconsistency:} Different copies of the meter bar, distributed around the world, showed slight variations in length when compared to each other.
\end{itemize}

By the early 20th century, advances in the understanding of atomic spectra led scientists to consider natural constants for defining standard units. Researchers began to explore the potential of defining the meter in terms of wavelengths of light, a method that would be unaffected by the physical and environmental limitations of a metal bar.

\medskip

The key breakthrough came when the meter was redefined in 1960 using the orange-red spectral line of krypton-86. This line was chosen because it could be measured with high precision using interferometry, a technique that splits light to form an interference pattern, which can then be used to measure distances extremely accurately.

\medskip

The transition from a physical standard to an optical one marked a significant advancement in metrology. This shift was driven by the need for a more reliable and universally accessible standard. The redefinition of the meter as $1\,650\,763.73$ wavelengths in vacuum of the radiation corresponding to the transition between the $2p_{10}$ and $5d_{5}$ quantum levels of the krypton-86 atom represented a move towards standards based on universal constants of nature. This paved the way for even more precise measurements and the eventual redefinition of the meter in 1983, which tied the unit directly to the speed of light and the definition of time.

\medskip

More precisely, the second is currently defined by the hyperfine transition of the ground state of the cesium-133 atom. It is the duration of $9\,192\,631\,770$ periods of the radiation corresponding to the transition between the two hyperfine levels of the ground state. Since 1983 (as reaffirmed in the 2019 SI redefinition), the speed of light in vacuum, $c$, has been fixed at exactly $299\,792\,458$ meters per second.

\medskip

Consequently, the meter is defined as the length of the path traveled by light in vacuum during a time interval of $1/299\,792\,458$ of a second. Mathematically, this implies that the meter is
$$
\frac{9\,192\,631\,770}{299\,792\,458} = \frac{656\,616\,555}{21\,413\,747} \sim 30.6633 
$$
times the wavelength of the hyperfine transition of cesium (which is of the order of $3.26\,\text{cm}$).

\medskip

What is manifest with this new choice of the unit of length (let us call it $L$) is that we now have the ability to communicate our ``unit of length'' to aliens without telling them to come to Paris! Arguably, this consideration should motivate us to choose a chemical element such as hydrogen, which is far more common in the universe than cesium. One striking advantage of this new choice of $L$ is that it is no longer ``localized'' (as the platinum bar was near Paris) but is available anywhere via the constancy of the spectral properties of atoms. Using a spectral line of an element to define the unit of length serves as yet another motivation for our transition to a spectral paradigm for geometry.

 \begin{center}
\centering
\includegraphics[scale=0.5]{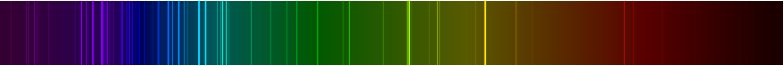}\\
\smallskip 
\smallskip
 Krypton emission spectrum

\end{center}

 \vskip 1cm

\vskip 1cm

  \begin{figure}[H]
\begin{center}
\includegraphics[scale=0.8]{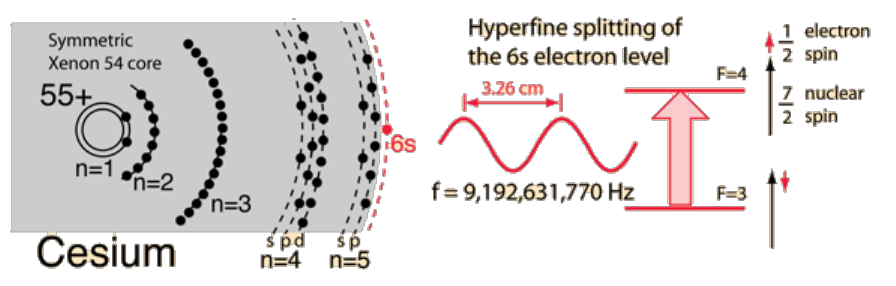}
\end{center}
\caption{In 1960, the 11th  General Conference on Weights and Measures (CGPM) redefined the unit of length as 1\,650\,763.73 wavelengths in vacuum of the orange radiation of isotope 86 of krypton. One has used, since the 13th CGPM in 1967, the hyperfine transition of cesium-133
between levels $F=4$ and $F=3$ of the state S$_{1/2}$ to define the second and hence the meter after fixing the speed of light.  The unit of length is then given roughly by 30.6633 wavelengths of the above hyperfine splitting.
}
\end{figure}

\medskip 

  \begin{figure}[H]
\begin{center}
\includegraphics[width=0.75\textwidth]{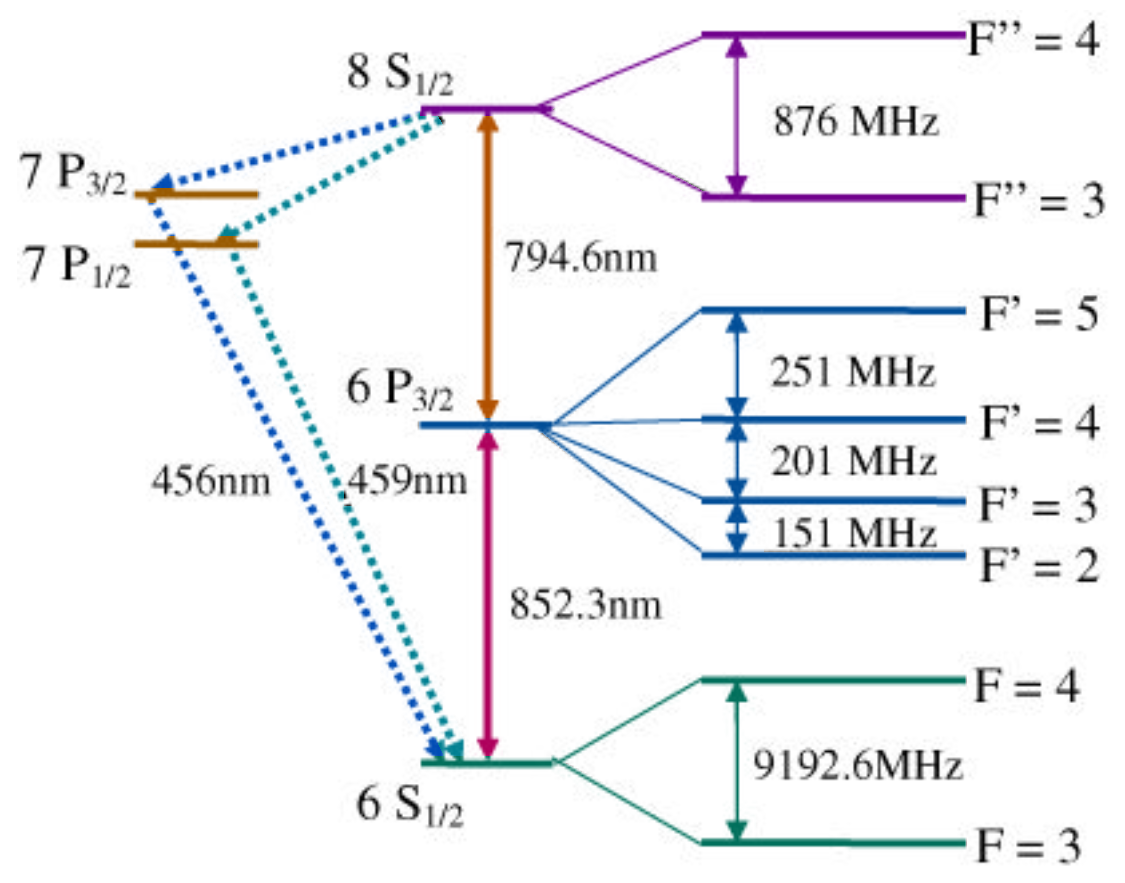}
\end{center}
\caption{The hyperfine splitting of the 6s electron level in the cesium atom.  }
\end{figure}

\medskip

\section{The Riemannian  line element and its quantum analogue}
\begin{quote}
	{\it ``Mathematics is not the rigid and rigidity-producing schema that the layman thinks it is; rather, in it we find ourselves at that meeting point of constraint and freedom that is the very essence of human nature."}\\
--- Hermann Weyl
\end{quote}

To understand the transition from the Riemannian  line element to its quantum analogue formally, let us imagine we have a set $X$ in which we can measure the \textit{distance} between any two points. Such a set is called a \textit{metric space}, where a metric $d(x, y)$ quantifies the distance between any two points $x$ and $y$ in $X$. 

A natural question to ask is: can we cast the distance function of a metric space in spectral terms? More precisely, can we define this distance function in terms of operators on a Hilbert space and their spectra? Instead of addressing this question in its most general form immediately, let us examine how we can express the distance function of a Riemannian manifold in spectral terms. As we shall see, this leads to a novel notion of space that we shall call a \textit{spectral shape}, of which Riemannian manifolds are only a special case.

Our guiding principles in casting the distance function in spectral terms should be:
\begin{enumerate}
\item  Duality:  Everything should be defined in terms of the algebra of functions  on the manifold and not its points. 
\item  Spectrality: Our formulas should only involve operators on the Hilbert space and their  spectra.  
\end{enumerate}
If we manage to do this, we create an opportunity to extend the notion of distance to noncommutative spaces. Let us see how this can be done. 

\begin{figure}[H]
\begin{center}
\includegraphics[scale=0.2]{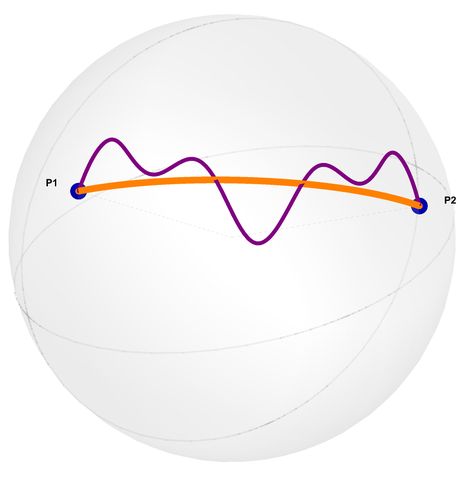}\\
\caption{Geodesic joining two points on a sphere, and an arbitrary path from $P_1$ to $P_2$.  }
\label{fig:geodesicsphere}
\end{center}
\end{figure}

As the reader will recall from the chapter on Riemann, the Riemannian paradigm of geometry is based on the square of the \textit{line element} $ds$. This was, of course, Riemann's way of describing a metric, namely via the expression:
$$
ds^2 = g_{\mu\nu}\,dx^\mu\,dx^\nu,
$$
where summation over repeated indices is implied. From this, Riemann showed how to define geometric notions like lengths of curves, distance between points, geodesics, and, most significantly, the curvature of a Riemannian manifold. In particular, the geodesic distance between points $p$ and $q$ on a Riemannian manifold $M$ is defined as:
\begin{equation}\label{eq6.1}
d(p,q) = \text{infimum of the lengths of the paths from } p \text{ to } q,
\end{equation}
where the length of a path $\gamma$ connecting $p$ and $q$ is computed as the integral of the line element:
\begin{equation}\label{eq6.2}
\text{Length of } \gamma = \int_\gamma ds = \int_\gamma \left(g_{\mu \nu} \, dx^{\mu} dx^{\nu} \right)^{1/2}.
\end{equation}
For a complete connected manifold, such as the sphere of Figure \ref{fig:geodesicsphere}, this infimum is the length of a shortest path from $p$ to $q$.

\bigskip

Our first task is  to see if  the geodesic distance  defined  by  \eqref{eq6.1} can be cast in the dual language of functions on $M$. The answer is yes, and remarkably we shall see that the answer essentially hinges on the commutation relation of quantum mechanics between position and momentum operators.  To start with, consider the commutation relation 
\begin{equation} \label{h1}  [ \frac{d}{dx}, f]= f^{\prime},
\end{equation} 
which easily follows from the Leibniz rule $(fg)'= f'g + fg'$,   which   we all learned in high school.    The reader will recognize that \eqref{h1}  is, up to a factor of $i$,  just a representation of the  Heisenberg commutation relation for position and momentum operators on the line. 
From this  we see that the Euclidean distance  for an interval $[a, b] \subset  \mathbb{R}$  has an alternative expression as  
$$ d(p, q) = |p- q| =  \sup \,  | f(p) - f(q)|, $$
where the supremum is taken over all smooth functions $f$ on $[a, b]$  that satisfy the relation 
 $$  \Vert [\frac{d}{dx}, f ] \Vert \leq 1.$$
 This is clear since using   \eqref{h1},  we have $  |f(p) -f(q)|  \leq |p-q|$ for all $f$ that satisfy  $  \Vert [\frac{d}{dx}, f ] \Vert \leq 1$, and the supremum is achieved by a linear function like $f(x) =x$. 
 Thinking  about  how to extend this result to get a similar formula for the Euclidean distance in higher dimensions can be an interesting problem for students of   calculus.  But let us give the answer for a much more general type of space, that is, a Riemannian manifold. 
 
\medskip  
In  general,  for a Riemannian  manifold,  we need to look for an analogue of $\frac{d}{dx}$, i.e., an  operator that is first order, and differentiates in all directions.  As we saw in Section \ref{DiracElectron}, Paul  Dirac had  to extract the square root of the Laplacian in order to obtain a relativistic form of the Schr\"odinger equation. For curved spaces,  Atiyah and Singer gave  a general definition  for the Dirac operator $D$ on a spin Riemannian manifold\endnote{For a definition of the Dirac operator on spin manifolds, see Section \ref{GTDirac}. To give an example, 
let us consider the 2-dimensional sphere \( S^2 \) with the standard round metric. The Dirac operator on \( S^2 \) acts on spinor fields defined on the sphere. In local coordinates, the Dirac operator can be written as:
\[
D = -i\sigma^a e_a^{\ \mu} \left( \partial_\mu + \frac{1}{4} \omega_{\mu bc} \sigma^{bc} \right),
\]
where:
\begin{itemize}
    \item \( \sigma^a \) are the Pauli matrices,  representing the Clifford algebra in dimension 2,
    \item \( e_a^{\ \mu} \) are the components of an orthonormal frame \( e_a = e_a^{\ \mu} \partial_\mu \),
    \item \( \omega_{\mu bc} \) are the components of the spin connection,
    \item \( \sigma^{bc} \) are the generators of the spin group \( \text{Spin}(2) \).
\end{itemize}
In local (spherical)   coordinates, we have:
\[
D = -i\sigma^1 \left( \frac{\partial}{\partial \theta} + \frac{1}{2}\cot \theta \right) - \frac{i\sigma^2}{\sin \theta} \frac{\partial}{\partial \varphi},
\]
where \( \sigma^1 \) and \( \sigma^2 \) are Pauli matrices:
\[
\sigma^1 = \begin{pmatrix} 0 & 1 \\ 1 & 0 \end{pmatrix}, \quad \sigma^2 = \begin{pmatrix} 0 & -i \\ i & 0 \end{pmatrix}.
\]
The eigenvalues of the Dirac operator on \( S^2 \) are given by:
\[
\lambda_{\pm k} = \pm \left(k + 1 \right), \quad k = 0, 1, 2, \dots
\]
Each eigenvalue \( \lambda_{\pm k} \) has multiplicity \( 2k + 2 \).
The corresponding eigenspinors \( \psi^{\pm}_{k,m} \) satisfy the equation:
\[
D \psi^{\pm}_{k,m} = \lambda_{\pm k} \psi^{\pm}_{k,m}.
\]
By separation of variables, an eigenspinor \( \psi^{\pm}_{k,m} \) can be written as:
\[
\psi^{\pm}_{k,m} = e^{i m \varphi}\begin{pmatrix} f_{k,m}(\theta)  \\ g_{k,m}(\theta) \end{pmatrix},
\]
where \( m = -k-\frac{1}{2}, -k+\frac{1}{2}, \dots, k+\frac{1}{2} \) and \( f_{k,m} \), \( g_{k,m} \) are functions of the polar angle \( \theta \) determined by the Dirac equation on \( S^2 \). The components of \( \psi^{\pm}_{k,m} \) are the spin-weighted spherical harmonics of spin weight \( \pm\frac{1}{2} \), which replace here the ordinary spherical harmonics \( Y_{k,m} \).}. Then, for this operator $D$  there is an  analogue of \eqref{h1}  which now looks like 
$$ [D, f]= c(df),$$
where $c (df)$ is the Clifford multiplication operator for $df$, the de Rham differential of $f$. Using this formula, one then shows\endnote{One first restricts to real-valued functions, \ie selfadjoint elements of the algebra of smooth functions.  In that case the norm of the Clifford multiplication $c(df)$ is the norm of the gradient $df$ of $f$. One then gets that the norm of $[D, f]$ is the Lipschitz norm of $f$ for the geodesic distance, which gives, when this norm is at most $1$, the inequality $\vert f(a)-f(b)\vert\leq$ geodesic distance $d(a,b)$. More precisely, one integrates the Cauchy-Schwarz inequality along any path $\gamma$ from $a$ to $b$. To get that the supremum of $\vert f(a)-f(b)\vert$ is the geodesic distance $d(a,b)$, one uses a smoothing of the geodesic distance function $d(a,x)$  of the same Lipschitz norm (see the paper:  
D. Azagra, J. Ferrera, F.  López-Mesas, and Y. Rangel, 
``Smooth approximation of Lipschitz functions on Riemannian manifolds," J. Math. Anal. Appl.  326 (2007), 1370-1378, for finer results).

 When one allows complex-valued functions, one shows that  the norm of the Clifford multiplication $c(df)$ is  greater  than  or equal to  the norm of the gradient $df$ of $f$, so the Lipschitz norm of $f$ is $\leq1$ if the norm of  $[D, f]$ is at most $1$, and this ensures that $\vert f(a)-f(b)\vert$ is at most the geodesic distance between $a$ and $b$, as required. We now give the proof of the inequality $\Vert df\Vert\leq \Vert c(df)\Vert$ in the complex case. Let $\mathcal{H}$ be a finite-dimensional Hilbert space of dimension $d$. Let $C_n$ denote the Clifford algebra generated by $n$ elements $\gamma_1, \dots, \gamma_n$ acting on $\mathcal{H}$. We assume the generators satisfy the canonical anticommutation relations and are selfadjoint:
$$
    \gamma_j \gamma_k + \gamma_k \gamma_j = 2 \delta_{jk} \id, \quad \text{and} \quad \gamma_j^* = \gamma_j,
$$
where $\id$ denotes the identity operator on $\mathcal{H}$. Note that this implies $\gamma_j^2 = \id$. Let $\xi$ be a linear combination of the generators with complex coefficients:
$$
    \xi = \sum_{j=1}^n a_j \gamma_j, \quad a_j \in \C.
$$
Let $N = \sum_{j=1}^n |a_j|^2$ be the sum of the squared moduli of the coefficients, and let $S = \norm{\xi}^2$ be the square of the operator norm (spectral norm) of $\xi$. Then, let us show that $N \leq S$. We proceed by comparing the trace of the operator $\xi^* \xi$ with its spectral radius.
Using the selfadjointness of the generators ($\gamma_j^* = \gamma_j$), the adjoint of $\xi$ is $\xi^* = \sum_{j=1}^n \overline{a_j} \gamma_j$. We compute the product:
\begin{align*}
    \xi^* \xi &= \left( \sum_{j=1}^n \overline{a_j} \gamma_j \right) \left( \sum_{k=1}^n a_k \gamma_k \right) \\
    &= \sum_{j,k} \overline{a_j} a_k \gamma_j \gamma_k.
\end{align*}
We separate the sum into diagonal ($j=k$) and off-diagonal ($j \neq k$) terms. Using $\gamma_j^2 = \id$, we obtain:
\begin{equation} \label{eq:expansion}
    \xi^* \xi = \left( \sum_{j=1}^n |a_j|^2 \right) \id + \sum_{j \neq k} \overline{a_j} a_k \gamma_j \gamma_k = N \id + \sum_{j \neq k} \overline{a_j} a_k \gamma_j \gamma_k.
\end{equation}
Let $\Tr(\cdot)$ denote the standard matrix trace on $\mathcal{B}(\mathcal{H})$. By linearity,
$$
    \Tr(\xi^* \xi) = N \Tr(\id) + \sum_{j \neq k} \overline{a_j} a_k \Tr(\gamma_j \gamma_k).
$$
We observe that for distinct indices $j \neq k$, the trace of the product $\gamma_j \gamma_k$ vanishes. Indeed, using the anticommutation relation $\gamma_j \gamma_k = - \gamma_k \gamma_j$ and the cyclicity of the trace $\Tr(AB) = \Tr(BA)$, we have:
$$
    \Tr(\gamma_j \gamma_k) = \Tr(-\gamma_k \gamma_j) = -\Tr(\gamma_k \gamma_j) = -\Tr(\gamma_j \gamma_k).
$$
This implies $2\Tr(\gamma_j \gamma_k) = 0$, so $\Tr(\gamma_j \gamma_k) = 0$. Consequently, the off-diagonal terms contribute zero to the trace:
\begin{equation} \label{eq:trace_identity}
    \Tr(\xi^* \xi) = N \cdot d.
\end{equation}
The operator $A = \xi^* \xi$ is positive semi-definite and selfadjoint. Its operator norm is equal to its largest eigenvalue (spectral radius):
$$
    S = \norm{\xi}^2 = \norm{\xi^* \xi} = \lambda_{\max}(A).
$$
Let $\lambda_1, \dots, \lambda_d$ be the eigenvalues of $A$. Since $A \geq 0$, all $\lambda_i \geq 0$. The trace is the sum of the eigenvalues:
$$
    \Tr(A) = \sum_{i=1}^d \lambda_i.
$$
Since each eigenvalue is bounded by the maximum eigenvalue, we have:
$$
    \sum_{i=1}^d \lambda_i \leq \sum_{i=1}^d \lambda_{\max}(A) = d \cdot S.
$$
Combining this with  equation  \eqref{eq:trace_identity}, we obtain:
$$
    N \cdot d \leq S \cdot d.
$$
Since the dimension $d$ is positive, we divide by $d$ to conclude:
$$
    N \leq S.
$$
}
that for any spin manifold the Riemannian distance  \eqref{eq6.1} is given   by the formula
\begin{equation}
d(a,b)=\,\sup\,\vert f(a)-f(b)\vert,   \quad \Vert [D,f]\Vert\leq 1.  \label{distance}
\end{equation}
This formula is the perfect dual of  $\eqref{eq6.1}$. Note how inf is replaced by sup and curves on $M$ are replaced by functions on $M$. That is, we are now probing the manifold not by classical curves  $ \gamma: \mathbb{R} \to M$, as Riemann would do,   but by `wave functions'  $f: M \to \mathbb{C}$, like in quantum mechanics, and we have replaced the classical line element $ds$ by its quantum analogue, the inverse of the Dirac operator $D$. Thus  the  Riemannian line element $ds$  now appears as  the {\it propagator} of the Dirac operator in quantum mechanics:\endnote{%
In quantum mechanics, a {\it propagator} is a mathematical object that describes the evolution of a quantum state over time. Given an initial quantum state, the propagator allows one to calculate the probability amplitude of finding the system in a particular final state after some time interval. In formal terms, the propagator is an integral kernel that connects the initial and final states according to the principles of quantum mechanics.
In relativistic quantum mechanics, where the Dirac equation governs the dynamics of particles like electrons, the propagator must account for relativistic effects. The  {\it Dirac propagator} specifically addresses the time evolution of a Dirac spinor field, which satisfies the Dirac equation:
\[
(i \gamma^\mu \partial_\mu - m) \psi(x) = 0,
\]
where \( \gamma^\mu \) are the gamma matrices satisfying the Clifford algebra, \( m \) is the mass of the particle, and \( \psi(x) \) is the Dirac spinor.
The Dirac propagator \( S_F(x - x') \) (often referred to as the {\it Feynman propagator}) is the Green’s function for the Dirac equation:
\[
(i \gamma^\mu \partial_\mu - m) S_F(x - x') = \delta^{(4)}(x - x').
\]}
\begin{equation}
ds=D^{-1}. \label{propagator}
\end{equation}
Here $D^{-1}$ is taken on the orthogonal of the kernel of $D$, which is finite-dimensional when the manifold is compact.
This formula will be our  springboard  and in fact the key to extending  the notion of Riemannian manifolds to a much more general setting of noncommutative spaces, called {\it spectral shapes}. Formula \eqref{distance} also connects Riemannian geometry to optimal transport theory and can be seen as the 
``Kantorovich dual"  of \eqref{eq6.1}.  In Section \ref{SSSection} we shall use the insight obtained from \eqref{propagator}, or equivalently  from \eqref{distance}, and the relevance of Dirac operators to cast the whole package into a new concept of space that  extends Riemannian geometry beyond its classical origin. 

\medskip
So, now we  have the possibility to measure distances without the need  for  paths joining two points as in \eqref{eq6.1}. And indeed one finds plenty of examples of totally disconnected spaces in which the new formula \eqref{distance} makes sense and gives sensible results while \eqref{eq6.1} would not, due to the absence of connected arcs. 
\begin{figure}[H]
\begin{center}
\includegraphics[scale=0.4]{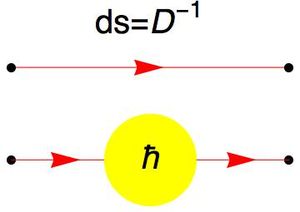}
\end{center}
\caption{Line element \label{line} }
\end{figure}
The link of this new definition of distances (and hence of geometry) with the quantum world appears in many ways: first the ``line element" ought to be an ``infinitesimal". This is indeed  the case,  since  on  a compact Riemannian spin manifold the above operator $ds$  defined by 
equation \eqref{propagator}  is compact, \ie  is an infinitesimal as explained in  Section  \ref{qcalculus}. But there are two more facts which help us to appreciate the relevance of the new concept: both are displayed in Figure \ref{line}. In the upper part the directed line is a common ingredient of Feynman diagrams;  it represents the fermionic internal legs of  diagrams and is called the ``fermion propagator".  Heuristically  it represents a very tiny interval of spacetime (modulo a bit of agility in understanding the physics language  and in particular the need to pass from the Minkowski signature to the Euclidean one) in which the fermion propagates. Mathematically it is our ``$ds$". The lower part of Figure \ref{line} displays an even more important feature: the above fermionic propagator undergoes quantum corrections due to its role in quantum field theory, and we can interpret these corrections as quantum corrections to the geometry!
In other words, what happens is that due to quantum field theory, the natural line element, which is at center stage defining the spectral geometry, does acquire quantum corrections, which can be understood in terms of formal power series in powers of  Planck's  constant $\hbar$.

\medskip 
At the conceptual level, these quantum corrections appear as subtle changes in the classical geometry.
Thus, the flexibility of the notion of spectral shape  appears in a crucial manner, inasmuch as the notion is flexible enough to incorporate these quantum corrections.
And in many ways, it differs radically from the standard way of considering metrics in terms of the $g_{\mu \nu}$, since, when considering the $g_{\mu \nu}$ as a basic entity of gravity, one very early on meets the problem of the compatibility of these entities with the quantum.
By contrast, when considering, as we do, the Dirac propagator as being at center stage, there is a very tempting first step in understanding the interaction of gravity with the quantum, which is, without trying to quantize gravity, to understand the effect of the other quantum fields on the geometry by means of the dressing of the Dirac propagator, namely the dressing of our line element.

\medskip 

Note also that there is another  conceptual difference that should be stressed in the sense that the new line element, defined as an operator, is by no means entirely specified by its square.
Its square would correspond to the inverse of a Laplacian or, if you want, in a naive manner, to the $ds^2$   of Riemann.
We know pretty well that extraction of square roots is a difficult task in general, and that you don't have uniqueness.
Here, the extraction of a square root of the Laplacian  is intimately related to the choice of a spin structure.
Moreover, the content of this extraction of square roots is intimately related to the profound relation between the Dirac operator taken as a $K$-homology fundamental class and the nature of the space as a manifold.

\section{Where are we?}

Imagine you are an inhabitant of a Riemannian manifold and wish to convey the geometric structure of your environment to a distant civilization. Describing the shape of your manifold with familiar mathematical terminology, such as ``a 3-dimensional compact Riemannian manifold with certain cohomology groups and volume,'' may be insufficient, especially if your audience lacks the conceptual framework of coordinates, dimensions, and cohomological classifications.
A more universal approach might involve describing spectral characteristics of the manifold, such as the spectrum of differential operators like the Laplace or Dirac operator. Spectral data offer a ``fingerprint'' for a manifold; however, they do not fully capture its geometry. We know from examples in spectral geometry that isospectral manifolds, that is,  those with identical spectra, are not necessarily isometric, meaning they may have different shapes despite having the same eigenvalues.
This problem is related  to a second, more specific question: how can inhabitants within the same manifold locate each other in a coordinate-free way? Giving precise coordinates in some coordinate system is not feasible, as these coordinates may vary widely depending on the chosen reference frame and may hold no intrinsic meaning.

\medskip 
In this section, we aim to address these questions by defining spectral invariants for Riemannian manifolds. These invariants are intended to capture the shape of the manifold in a way that is intrinsic and comprehensive. Our goal is to construct a framework that can answer two foundational questions:

\begin{itemize}
    \item \textbf{Global identification:} Can we uniquely specify a Riemannian manifold by a complete set of invariants, particularly spectral invariants, that fully describe its shape?
    
    \item \textbf{Local identification:} Can we specify a point within a Riemannian manifold in an invariant manner, independent of any chosen coordinate system?
\end{itemize}

Let $X$ be a compact Riemannian spin manifold of dimension $d$, and let $\mathcal{H} = L^2(X, S)$ be the Hilbert space of square-integrable spinors. We consider two commutative von Neumann algebras acting on $\mathcal{H}$: the spatial algebra $\mathcal{A} = L^\infty(X)$ acting by pointwise multiplication, and the spectral algebra $\mathcal{B} = \ell^\infty(D)$ generated by the bounded functions of the Dirac operator.
Considered in isolation, the pair $(\mathcal{A}, \mathcal{H})$ contains no geometric information beyond the multiplicity $2^{[d/2]}$. By Maharam's theorem on the classification of measure spaces, combined with the Hahn-Hellinger theory of spectral multiplicity, any two compact spin manifolds of the same dimension yield unitarily equivalent spatial pairs. The algebra $\mathcal{A}$ is simply the standard atomless commutative von Neumann algebra, acting with uniform multiplicity $2^{[d/2]}$. It is a featureless ``position space."
Similarly, the spectral pair $(\mathcal{B}, \mathcal{H})$ contains only the multiplicities of the Dirac eigenvalues; it does not determine the local geometry or the topology of $X$.
The central thesis of this chapter is that the entire Riemannian geometry of $X$, i.e., its metric, topology, and spin structure, emerges from the spectrum of $D$ and the relative position of $\mathcal{A}$ and $\mathcal{B}$ inside the algebra of all bounded operators $\mathcal{L}(\mathcal{H})$. We quantify this relative position via a unitary equivalence class which we call the \emph{Dirac Mixing}. Just as the CKM matrix\endnote{%
In the Standard Model of particle physics, the Cabibbo-Kobayashi-Maskawa (CKM) matrix describes the mixing of the three generations of quarks. This mixing matrix is essential for understanding weak interactions and the observed phenomena of flavor-changing processes among quarks. The CKM matrix encodes how the flavor eigenstates of quarks, defined by their weak interactions, relate to their mass eigenstates, defined by their masses. This structure leads to the prediction of phenomena such as \textit{quark flavor oscillations} and \textit{CP violation}.

Quarks exist in three generations, each a pair of an \textit{up-type} quark (\(u\), \(c\), \(t\)) and a \textit{down-type} quark (\(d\), \(s\), \(b\)). In the Standard Model, these quarks participate in weak interactions, and the weak eigenstates do not align with the mass eigenstates. The transformation between these two sets of states is achieved through the CKM matrix \( V_{\text{CKM}} \).
The CKM matrix, proposed by Nicola Cabibbo and later extended by Makoto Kobayashi and Toshihide Maskawa, is a \(3 \times 3\) unitary matrix. This matrix \( V_{\text{CKM}} \) relates the weak eigenstates \((d', s', b')\) to the mass eigenstates \((d, s, b)\) of the down-type quarks as follows:
\[
\begin{pmatrix} d' \\ s' \\ b' \end{pmatrix} = V_{\text{CKM}} \begin{pmatrix} d \\ s \\ b \end{pmatrix},
\]
where
\[
V_{\text{CKM}} = \begin{pmatrix} V_{ud} & V_{us} & V_{ub} \\ V_{cd} & V_{cs} & V_{cb} \\ V_{td} & V_{ts} & V_{tb} \end{pmatrix}.
\]
Each element \( V_{ij} \) (where \( i \in \{u, c, t\} \) and \( j \in \{d, s, b\} \)) represents the probability amplitude for a transition between an up-type quark of flavor \( i \) and a down-type quark of flavor \( j \) during a weak interaction.

\medskip 
As a unitary matrix, \( V_{\text{CKM}} \) satisfies the condition \( V_{\text{CKM}}^\dagger V_{\text{CKM}} = I \). It has four independent parameters: three mixing angles \( \theta_{12} \), \( \theta_{13} \), and \( \theta_{23} \), and one phase \( \delta \) that introduces CP violation. A popular parameterization of the CKM matrix is given by:
\[
V_{\text{CKM}} = \begin{pmatrix} c_{12} c_{13} & s_{12} c_{13} & s_{13} e^{-i \delta} \\ -s_{12} c_{23} - c_{12} s_{23} s_{13} e^{i \delta} & c_{12} c_{23} - s_{12} s_{23} s_{13} e^{i \delta} & s_{23} c_{13} \\ s_{12} s_{23} - c_{12} c_{23} s_{13} e^{i \delta} & -c_{12} s_{23} - s_{12} c_{23} s_{13} e^{i \delta} & c_{23} c_{13} \end{pmatrix},
\]
where \( c_{ij} = \cos \theta_{ij} \) and \( s_{ij} = \sin \theta_{ij} \).
The phase \( \delta \) in the CKM matrix is responsible for CP violation in the quark sector. CP violation occurs when the symmetry of charge conjugation (C) and parity (P) transformations is broken, meaning that the laws of physics differ for particles and their antiparticles. The unitarity of the CKM matrix gives rise to the so-called \textit{unitarity triangles}, which are graphical representations of the complex relationships between the elements of \( V_{\text{CKM}} \). The area of these triangles is directly proportional to the measure of CP violation.

\medskip 

The CKM matrix plays a crucial role in describing processes such as:
\begin{itemize}
    \item {\it Flavor-changing weak decays}, where quarks transform from one flavor to another via the weak force, for example, \( \overline{K^0} \rightarrow \pi^+ e^- \overline{\nu}_e \).
    \item {\it Quark oscillations}, such as \( B^0 \)-\( \overline{B^0} \) mixing.
    \item {\it CP violation in meson decays}, which has been observed experimentally and provides constraints on the parameters of the CKM matrix.
\end{itemize}
The CKM matrix is an essential feature of the Standard Model, encapsulating the structure of quark mixing and the origin of CP violation in weak interactions. It provides insight into the relationship between quark generations and has significant implications for understanding particle interactions and symmetry violations in nature.}
 in particle physics measures the misalignment between the mass and weak-interaction eigenbases, the Dirac Mixing measures the global misalignment between position and momentum spaces on a curved manifold. 

\medskip 

 Let us explain how one proceeds with the reconstruction: the first step is to use the subspace $\mathcal D\subset \mathcal{H}$ which is the intersection of the domains of all positive powers of the Dirac operator. By the Sobolev theorem this is the space of $C^\infty$ (smooth) sections of the spinor bundle. It follows that the subalgebra $C^\infty(X)$ of smooth functions on $X$ is recovered by the condition, for $f \in L^\infty(X)$, that the operator of multiplication by $f$ preserves the subspace $\mathcal{D}$. Having identified the smooth subalgebra $C^\infty(X)$ purely through the interaction of the spatial algebra $\mathcal{A}$ with the spectral domain $\mathcal{D}$, one recovers the topological space $X$ as the space of characters (maximal ideals) of the norm closure of $C^\infty(X)$. The points of our manifold are thus emergent features of this algebraic structure.
Furthermore, the Riemannian metric is recovered by measuring the degree of noncommutativity between the position and momentum spaces. While the unbounded Dirac operator $D$ is affiliated with the spectral algebra $\mathcal{B}$, its interaction with the spatial algebra allows us to define the geodesic distance between any two emergent points $x, y \in X$ via the distance formula \eqref{distance}.

We recover the volume form $d\text{vol}(x)$ using the dictionary of the quantized calculus, \ie using the Dixmier trace
$$
\int_X f(x)\,d\text{vol}(x)= \frac{(4\pi)^{d/2}\,\Gamma(d/2+1)}{2^{[d/2]}}\,\int\!\!\!\!\!\!  \stackrel{-}{} f \, {\vert D\vert}^{-d}.
$$
Here ${\vert D\vert}^{-d}$ is taken on the orthogonal of the kernel of $D$, which is finite-dimensional.
To explicitly describe the relative position of the spatial von Neumann algebra $\cA = L^\infty(X)$ with respect to the Dirac operator $D$, let us assume for simplicity that the spectrum of $D$ has multiplicity $1$ (which is expected to be the generic case for Riemannian metrics in dimensions other than $2$, $3$ and $4$ modulo $8$). In dimensions $2$, $3$ and $4$ modulo $8$, every eigenspace of $D$ is quaternionic, so that the least multiplicity is one quaternionic dimension; in dimension $3$, Mattias Dahl proved that for a generic metric every eigenvalue has this least multiplicity. The paper cited below handles multiplicity by replacing the phase of each eigenvector with the unitary group of its eigenspace. We fix,  for each eigenvalue $\lambda \in \Spec(D)$, a normalized eigenvector $\xi_\lambda \in \cH$. 

One then obtains a matrix $\rho_{\lambda,\mu}$, indexed by $\Spec(D) \times \Spec(D)$, of normal linear forms on $\cA = L^\infty(X)$ defined by:
\begin{equation}
    \rho_{\lambda,\mu}(f) := \langle \xi_\lambda \mid f \xi_\mu \rangle_{\cH} = \int_X f(x) \langle \xi_\lambda(x), \xi_\mu(x) \rangle_{S_x} \, d\text{vol}(x).
\end{equation}
Thus, by construction, the matrix elements $\rho_{\lambda,\mu}$ belong to $L^1(X)$ and define, almost everywhere on $X$, a field of infinite matrices $\rho(x)$ with entries:
\begin{equation}
    \rho_{\lambda,\mu}(x) = \langle \xi_\lambda(x), \xi_\mu(x) \rangle_{S_x}.
\end{equation}
Crucially, at any point $x \in X$, the infinite matrix $\rho(x)$ has a finite rank exactly equal to the dimension of the spinor fiber $S_x$, which is the multiplicity of the representation of $\cA$ (i.e., $m = 2^{[d/2]}$). The matrix $\rho(x)$ indicates the location of $x$ with respect to the spectral system, providing a way to locate oneself invariantly in a purely spectral manner. 

\medskip

This pointwise spectral signature reveals\endnote{For more details see: Connes, A. (2008). A unitary invariant in Riemannian geometry. International Journal of Geometric Methods in Modern Physics, 5(8), 1215-1242.} two profound geometric structures underlying the Dirac Mixing: an embedding into an infinite-dimensional Grassmannian, and a discrete gauge theory on the spectrum of $D$.

\subsubsection*{The spinor frame bundle and rank-$m$ factorization}

Because the Dixmier trace fixes the local scale, the map $x \mapsto \rho(x)$ is a strictly well-defined embedding of $X$ into the space of positive Hermitian forms of rank $m$ on the finitely supported sequences indexed by $\Spec(D)$. 

Since $\rho(x)$ has rank $m$, it factors through an orthonormal frame of the spinor fiber $S_x$, which gives $m$ vectors $V_1(x), \dots, V_m(x)$ in the spectral space, such that the matrix elements decompose as:
\begin{equation}
\rho_{\lambda,\mu}(x) = \sum_{a=1}^m \overline{V_{a,\lambda}(x)}\, V_{a,\mu}(x),
\end{equation}
where $V_{a,\lambda}(x)$ is the $a$-th component of $\xi_\lambda(x)$ in this frame. 

\medskip

Geometrically, these $m$ vectors represent the canonical reconstruction of the spinor bundle directly from the momentum space. The vectors $V_a(x)$ correspond to the components of the spectral evaluation map expressed in a local orthonormal frame of the spinor fiber $S_x$.

\medskip

The ambiguity in choosing these vectors is the full unitary group $U(m)$, acting on the frame at each point $x \in X$: the spectral data reconstruct the spinor bundle $S \to X$ as a $U(m)$-bundle.

\subsubsection*{Gauge ambiguity and Bargmann invariants}

While the matrix $\rho(x)$ provides a powerful spectral coordinate system, it depends on the initial choice of the eigenvectors $\xi_\lambda$. Because the spectrum of $D$ is assumed to be simple, each eigenvector is uniquely determined only up to a phase $e^{i\theta_\lambda} \in U(1)$. Under a change of phase $\xi_\lambda \mapsto e^{i\theta_\lambda} \xi_\lambda$, the entries of the spectral matrix transform as:
\begin{equation}
    \rho_{\lambda,\mu}(x) \longmapsto e^{i(\theta_\mu - \theta_\lambda)} \rho_{\lambda,\mu}(x).
\end{equation}
This transformation rule demonstrates that the phase ambiguity acts as a $U(1)$ gauge transformation on the discrete space $\Spec(D)$. To extract the intrinsic, gauge-invariant relative position of the algebras, one must construct quantities that are invariant under this action.

\medskip

Just as in the study of geometric phases in quantum mechanics, the gauge-invariant information is captured by the holonomies of this discrete gauge field, known as Bargmann invariants. For any cycle of eigenvalues $\lambda_1, \lambda_2, \dots, \lambda_n \in \Spec(D)$ and any points $x_1, x_2, \dots, x_n \in X$, the cyclic product
\begin{equation}
    B_{\lambda_1, \lambda_2, \dots, \lambda_n}(x_1, x_2, \dots, x_n) := \rho_{\lambda_1, \lambda_2}(x_1) \rho_{\lambda_2, \lambda_3}(x_2) \cdots \rho_{\lambda_n, \lambda_1}(x_n)
\end{equation}
is strictly invariant under the choice of phases. These Bargmann invariants, evaluated at the emergent points $x_1, \dots, x_n \in X$, together determine the Dirac Mixing between the spatial and spectral von Neumann algebras.

\medskip 

\subsubsection*{Points as correlation matrices and the emergence of space}

Ultimately, the Dirac Mixing invariant should be interpreted as quantifying the correlations between the possible frequencies of the geometric  system. In this view, a ``point'' of the geometric space $X$ is no longer a fundamental entity, but can instead be thought of as a correlation matrix,  a specific positive Hermitian matrix $\rho_{\lambda,\mu}$ which encodes the scalar product at that location between the eigenfunctions of the Dirac operator associated to various frequencies (i.e., the eigenvalues of $D$).

\medskip

It is quite compelling to realize that our very faith in the objective existence of ``outer space'' is based precisely on the strong correlations that exist between different frequencies, as encoded by these matrices $\rho_{\lambda,\mu}$. It is because of these deep spectral correlations that the infrared picture of the Milky Way is not fundamentally different from its visible light counterpart, which can be seen with the naked  eye on a clear night. The macroscopic illusion of a coherent, unified geometric space is simply the macroscopic manifestation of this highly structured infinite-dimensional mixing matrix.

\section{Gravity and spectral action}

What we have seen in the previous section on where  we are is that the most natural invariants of the geometry of a space are spectral.
And gravity, almost by definition, is a theory whose natural observables have to be invariants of a geometry.
In a way, one can say that the great message of Einstein is that  physics is governed by the geometry of spacetime and in fact by invariants of this geometry.
There is a confusion in the ordinary explanation of this, which is to talk about diffeomorphism invariance, and we shall come back to that later when we discuss the fact that gravity is a symmetry-breaking theory.

\medskip 

Now if one adopts this idea that the observables in gravity are invariants of a geometry, it is quite natural to look for the Lagrangian of physics in the form of such an invariant.
But there are very simple properties which this type of invariant will have to satisfy. 
The simplest one will be what  we shall call additivity, namely the fact that if we evaluate a space which is a disjoint union of two spaces, then we should get the sum of the evaluation on the first space and the evaluation on the second space.
Now when you try to find spectral invariants which have this property,  in other words, invariants which only depend on the spectrum of the line element, or, inversely, of the Dirac operator, then what you find is that such additive invariants are of a certain form.

\medskip 
They are in fact given by the trace of a test function applied to the Dirac operator; we take this test function even, which makes it a function of the square of the Dirac operator, 
\[
S[D] = \text{Tr}(f(D^2/\Lambda^2)).
\]
The function $f$ is unspecified at the moment, but because it is applied to $D^2$, and the Dirac operator has the dimension of  energy,
one needs to divide $D^2$ by the square of an energy to obtain a dimensionless entity. This defines an energy scale $\Lambda$ which will play a role throughout. 
\medskip 

Now it turns out, as is  well known in mathematics, that one  can expand the trace of a function of an operator such as the Dirac operator, in terms of the  so-called DeWitt-Gilkey-Seeley coefficients, and  one obtains   a series of powers of this 
parameter $\Lambda$.\endnote{%
The DeWitt-Gilkey-Seeley asymptotic expansion is a powerful tool for analyzing the heat kernel associated with a second-order elliptic operator acting on sections of a vector bundle over a closed Riemannian manifold. This expansion finds applications in spectral geometry, index theory, and theoretical physics.
Let \( M \) be a closed \( n \)-dimensional Riemannian manifold with metric \( g \), and let \( E \to M \) be a vector bundle with fiber metric \( h \). Suppose \( P \) is a second-order, selfadjoint elliptic differential operator acting on sections of \( E \). We assume that \( P \) is of Laplace type, that is, of the form
\[
P = \nabla^* \nabla - V,
\]
where \( \nabla \) is a compatible connection on \( E \), \( \nabla^* \) is its formal adjoint, and \( V \) is a smooth section of the endomorphism bundle \( \operatorname{End}(E) \) over \( M \).
The heat kernel \( K(t, x, y) \) for \( P \) is the fundamental solution to the heat equation
\[
\frac{\partial}{\partial t} K(t, x, y) + P K(t, x, y) = 0, \quad K(0, x, y) = \delta(x - y) \cdot \text{Id}_E,
\]
where \( t \) is a time parameter and \( x, y \in M \). For small \( t > 0 \), the fiber trace of the heat kernel on the diagonal has an asymptotic expansion of the form
\[
\operatorname{Tr} K(t, x, x) \sim \frac{1}{(4 \pi t)^{n/2}} \sum_{k=0}^{\infty} a_k(x, P) \, t^k,
\]
where \( a_k(x, P) \) are known as the \textit{heat kernel coefficients} or \textit{Seeley-DeWitt coefficients}. These coefficients \( a_k(x, P) \) are numbers, traces of endomorphisms of the fiber \( E_x \) at \( x \), and encode local geometric information about \( M \), \( E \), and the operator \( P \).
The coefficients \( a_k(x, P) \) capture important geometric and analytic information. Here, we describe the first few terms in the expansion:

\begin{itemize}
\item The zeroth term \( a_0(x, P) \) represents the local dimension of the fiber \( E_x \) and is given by
\[
a_0(x, P) = \operatorname{Tr}(\text{Id}_E),
\]
where \( \operatorname{Tr}(\text{Id}_E) \) denotes the trace of the identity endomorphism on \( E_x \). If \( E \) is a rank-\( r \) bundle, then \( a_0(x, P) = r \). This term reflects the volume of the manifold and does not depend on curvature.

\item The first term \( a_1(x, P) \) involves the scalar curvature \( R \) of \( M \) and the trace of \( V(x) \), and is given by
\[
a_1(x, P) = \operatorname{Tr}\left(\frac{R}{6} \cdot \text{Id}_E + V\right).
\]
This term reflects the interaction between the geometry of \( M \) and the bundle \( E \) via the scalar curvature and potential term \( V \).

\item The second term \( a_2(x, P) \) is more intricate, involving the Riemann curvature tensor \( R_{ijkl} \) of \( M \), the Ricci curvature tensor \( R_{ij} \), the endomorphism \( V \), and the curvature \( \Omega \) of the connection \( \nabla \) on \( E \). It is given by
\[
a_2(x, P) = \frac{1}{360} \operatorname{Tr} \left( (5R^2 - 2 R_{ij} R^{ij} + 2 R_{ijkl} R^{ijkl}) \cdot \text{Id}_E + 60 R V + 180 V^2 + 30 \Omega_{ij} \Omega^{ij} \right),
\]
up to divergence terms (multiples of \( \Delta R \) and \( \Delta V \)), whose integral over \( M \) vanishes, and where \( \Omega_{ij} = [\nabla_i, \nabla_j] \) are the components of the curvature of the connection \( \nabla \). This term captures the detailed interactions between the curvature of the base manifold \( M \), the geometry of \( E \), and the operator \( P \).
\end{itemize}

Each coefficient \( a_k(x, P) \) conveys specific information about the local geometry of \( M \) and the vector bundle \( E \) on which \( P \) acts. The asymptotic expansion of \( \operatorname{Tr} K(t, x, x) \) for small \( t \) finds applications in various fields:
\begin{itemize}
    \item {\it Spectral geometry}: Integrating the fiber trace of the heat kernel \( K(t, x, x) \) over \( M \) reveals spectral invariants associated with \( P \), providing insights into the global structure of \( M \).
    \item {\it Index theory}: The expansion plays a crucial role in the heat equation proof of the Atiyah-Singer index theorem. 
    \item {\it Quantum field theory}: The heat kernel expansion aids in the computation of effective actions and anomalies, with each term giving a specific term of the one-loop effective action.
\end{itemize}}

\medskip

When evaluated on a four-dimensional geometry, the asymptotic expansion of the spectral action $\operatorname{Tr}(f(D^2/\Lambda^2))$ in terms of the cutoff scale $\Lambda$ reveals a profound connection to classical physics. The expansion begins with a leading term proportional to $\Lambda^4$, multiplied by the total volume of the manifold. The crucial second term, proportional to $\Lambda^2$, is precisely the integral of the scalar curvature,  recovering the Einstein-Hilbert action of general relativity.

\medskip 

However, this elegant geometric recovery initially presented a severe and puzzling physical problem. The leading term, being of order $\Lambda^4$, vastly dominates the Einstein-Hilbert term at high energies. In the context of physics, this corresponds to an enormous cosmological constant that overwhelmingly dictates the behavior of the action functional. This glaring discrepancy threatened to render the spectral action physically unviable as a fundamental theory.

\medskip

This disturbing situation was deeply reminiscent of the crisis in pre-quantum physics, where classical electrodynamics predicted the inevitable and catastrophic collapse of the electron into the atomic nucleus. Just as that classical paradox was resolved by the advent of quantum mechanics, the cosmological constant problem in the spectral action eventually found a profound, albeit delayed, resolution through a deeper algebraic structure.

\medskip

The solution emerged from the ultimate formulation of the theory: the \emph{higher Heisenberg relation} between the Dirac operator (representing momentum) and the Feynman slash of the coordinates (representing space), which will be explained in Section \ref{emerging}. This fundamental algebraic constraint induces a strict quantization of the geometric volume. Consequently, when one considers fluctuations of the spectral action, the dominant cosmological term plays no dynamical role; the volume cannot be varied continuously in perturbation theory.

\medskip

This quantization of volume was a crucial conceptual breakthrough. It neutralized the catastrophic $\Lambda^4$ term, making the spectral action a viable candidate for the fundamental action functional of nature.

\medskip 

\section{The global notion of manifold}
The concept of a \textit{spectral shape} has deep roots in pure mathematics, particularly in our understanding of smooth manifolds. While defining a manifold locally via charts, namely by gluing open subsets of finite-dimensional vector spaces, is relatively straightforward, achieving a comprehensive global understanding is far more difficult. We will focus here on the concept of a  compact, oriented smooth manifold.

\medskip 

To characterize manifolds, one starts by identifying global properties of the underlying space, initially studying it up to  homotopy. This approach yields a broader category of spaces, namely  \textit{Poincar\'e complexes}. These are CW complexes \( X \) that satisfy Poincar\'e duality with respect to the fundamental homology class, using coefficients in \( \mathbb{Z} \). Considering the  fundamental group \( \pi_1(X) \) and assuming Poincar\'e duality with arbitrary local coefficients is crucial here. In the case of a simply connected space, \textit{Spivak's theorem}
 establishes the existence (and uniqueness up to stable fiber homotopy equivalence) of a spherical fibration—the Spivak normal bundle \( p: E \to X \). This fibration has fibers \( p^{-1}(x) \) with the homotopy type of a sphere and satisfies the covering homotopy property. At this stage, however, we are still far from identifying a genuine manifold. To obtain a smooth manifold, we require a vector bundle whose associated spherical fibration matches \( p: E \to X \). Conversely, Novikov and Browder showed in the 1960s that, for simply connected complexes of dimension at least 5, such a bundle yields a smooth manifold once a surgery obstruction vanishes. While differences between piecewise linear (PL) and smooth structures exist, they do not impact the 4-dimensional case, which is of particular interest here.

\medskip 

The first major connection between spectral shapes  and manifolds can be seen  using  a  result of   Dennis Sullivan\endnote{For a discussion of the work of Browder, Novikov and Sullivan see the Epilogue in 
Milnor, J., and Stasheff, J., \textit{Characteristic Classes}, Annals of Mathematics Studies, Princeton University Press, 1974.}: at odd primes,  a PL-bundle is equivalent  to a spherical fibration with a \( KO \)-orientation. This suggests that the defining property of a manifold is Poincar\'e duality not merely in traditional homology but in the more refined theory of \( KO \)-homology. The extra precision of \( KO \)-homology is significant; the fundamental class \( [X] \in KO_*(X) \) contains all the Pontryagin class information, which cannot be fully determined by homotopy type alone. In simply connected cases, only the {\it signature class}  is fixed by homotopy type, leaving other structures undetermined.

\medskip 

The second crucial connection to spectral shapes  arises in the context of the \textit{index theorem} through the work of \textit{Atiyah and Singer}. They recognized that 
elliptic operators on Hilbert spaces provide a natural realization of \( KO \)-homology cycles. This concept was expanded by \textit{Brown-Douglas-Fillmore}, \textit{Voiculescu}, and \textit{Mishchenko}, ultimately taking on a definitive form in \textit{Kasparov’s bivariant theory} in the late 1970s. As far as \textit{\( K \)-homology} cycles are concerned,\footnote{The distinction between \( K \) and \( KO \) is essential, leading to the real structure.} Atiyah’s original definition remains highly relevant: a \textit{\( K \)-homology cycle} on a compact space \( X \) is defined by a representation of the algebra \( C(X) \) (the algebra of continuous complex-valued functions on \( X \)) on a Hilbert space \( \mathcal{H} \), along with a \textit{Fredholm operator} \( F \) on the same space. This operator must satisfy a simple compatibility condition, commuting with the action of \( C(X) \) modulo compact operators.

\medskip 

One remarkable aspect of this representation of \( K \)-homology cycles is that it does not depend on the commutativity of \( C(X) \). To upgrade a \( K \)-homology cycle to a \textit{\( KO \)-homology} cycle, a \textit{real structure} is introduced\endnote{Connes, A., \textit{Noncommutative Geometry and Reality}, Journal of Mathematical Physics, 1995.}: an anti-linear unitary operator \( J \) on \( \mathcal{H} \) that mirrors the algebraic properties of the \textit{charge conjugation operator} in physics.

\medskip

In the classical case of spin manifolds, the $KO$-dimension {\bf n} is simply the metric dimension $n$ modulo 8. The metric, or spectral,  dimension is given in spectral terms by Weyl's asymptotic law\endnote{
For a compact Riemannian manifold \( M \) of dimension \( n \) with Dirac operator \( D \), the eigenvalues \( \lambda_k \) of \( D \) grow asymptotically according to Weyl's asymptotic formula. The counting function \( N(\lambda) \), which counts the number of eigenvalues of \( D \) with absolute value less than \( \lambda \), satisfies:
\[
N(\lambda) \sim \frac{\omega_n \, \operatorname{Vol}(M)2^{[n/2]}}{(2\pi)^n} \, \lambda^n,
\]

where:
\begin{itemize}
    \item \( \omega_n = \frac{\pi^{n/2}}{\Gamma(n/2+1)} \) is the volume of the unit ball in \( \mathbb{R}^n \),
    \item \( \operatorname{Vol}(M) \) is the Riemannian volume of the manifold \( M \),
    \item \( n \) is the dimension of \( M \),
    \item \( \Gamma \) is the Gamma function.
\end{itemize}

This formula implies that the number of eigenvalues grows proportionally to \( \lambda^n \), and the constant of proportionality involves both the volume of the manifold and factors determined by its dimension. This asymptotic behavior is a spectral invariant, revealing information about the geometric properties of the manifold through the growth rate of the eigenvalues of the Dirac operator.}
\[
N(\lambda) \sim \frac{\omega_n \, \operatorname{Vol}(M)2^{[n/2]}}{(2\pi)^n} \, \lambda^n. 
\]
For more
general noncommutative spectral shapes, however, the two notions of dimension  become
independent, since there are spaces $F$ of  metric dimension $0$ but of
arbitrary $KO$-dimension.

\section{Spectral shapes}
\label{SSSection}
\begin{quote}
{\it ``The questions about the infinitely great are for the interpretation of nature useless questions. But this is not the case with the questions about the infinitely small. It is upon the exactness with which we follow phenomena into the infinitely small that our knowledge of their causal relations essentially depends. The progress of recent centuries in the knowledge of mechanics depends almost entirely on the exactness of the construction which has become possible through the invention of the infinitesimal calculus, and through the simple principles discovered by Archimedes, Galileo, and Newton, and used by modern physic. But in the natural sciences which are still in want of simple principles for such constructions, we seek to discover the causal relations by following the phenomena into great minuteness, so far as the microscope permits. Questions about the measure-relations of space in the infinitely small are not therefore superfluous questions.

\medskip 
If we suppose that bodies exist independently of position, the curvature is everywhere constant, and it then results from astronomical measurements that it cannot be different from zero; or at any rate its reciprocal must be an area in comparison with which the range of our telescopes may be neglected. But if this independence of bodies from position does not exist, we cannot draw conclusions from metric relations of the great, to those of the infinitely small; in that case the curvature at each point may have an arbitrary value in three directions, provided that the total curvature of every measurable portion of space does not differ sensibly from zero. Still more complicated relations may exist if we no longer suppose the linear element expressible as the square root of a quadric differential. Now it seems that the empirical notions on which the metrical determinations of space are founded, the notion of a solid body and of a ray of light, cease to be valid for the infinitely small. We are therefore quite at liberty to suppose that the metric relations of space in the infinitely small do not conform to the hypotheses of geometry; and we ought in fact to suppose it, if we can thereby obtain a simpler explanation of phenomena.

\medskip 
The question of the validity of the hypotheses of geometry in the infinitely small is bound up with the question of the ground of the metric relations of space. In this last question, which we may still regard as belonging to the doctrine of space, is found the application of the remark made above; that in a discrete manifoldness, the ground of its metric relations is given in the notion of it, while in a continuous manifoldness, this ground must come from outside. Either therefore the reality which underlies space must form a discrete manifoldness, or we must seek the ground of its metric relations outside it, in binding forces which act upon it.

\medskip 
The answer to these questions can only be got by starting from the conception of phenomena which has hitherto been justified by experience, and which Newton assumed as a foundation, and by making in this conception the successive changes required by facts which it cannot explain. Researches starting from general notions, like the investigation we have just made, can only be useful in preventing this work from being hampered by too narrow views, and progress in knowledge of the interdependence of things from being checked by traditional prejudices.

\medskip 
This leads us into the domain of another science, of physic,  into which the object of this work does not allow us to go to-day."}\\
--- Bernhard Riemann, Habilitation Lecture, the last section.

\end{quote}

In a way  we are now at a point  where Riemann ended his Habilitation Lecture with the words quoted above.  With characteristic open-mindedness and imagination, he carefully asserted that the final judge in the determination of the true geometry of the space we live in cannot be sought, as was always assumed by his predecessors, in the existence of rigid bodies in space or properties of light rays, but in hitherto {\it unknown forces} that bind
space at infinitely small distances. He also envisaged the possibility of   space being discrete.  We are now going to propose a  new paradigm for geometry that ensures the line element does  encapsulate all the binding forces known so far
and is flexible enough to follow the inward-bound quest  for the geometric structure of space  at microscopic distances.
The new paradigm, which is simultaneously  spectral and noncommutative,  extends the Riemannian paradigm. We shall later   explain  to what  extent the new paradigm  allows one to go further in the query of Riemann on probing  the  physical space  in the infinitely  small.

\medskip 

 A {\it spectral shape},   in its most basic form,   is given by a spectral triple 
$$(\cA,\cH,D),$$
 where $\cA$ is an algebra of bounded operators in the  Hilbert space $\cH$ and  $D$ is a selfadjoint operator, generally unbounded, acting in the same Hilbert space $\cH$.   The algebra $\cA$ need not be commutative any more.  Intuitively, the algebra $\cA$ represents the algebra of  functions on  a noncommutative space,  and the operator $D$ plays the role of the inverse line element. We said $D$ can be unbounded,  but the commutators
$$ [D, a]$$
should  be bounded for all\footnote{More generally for elements in a dense subalgebra.} $a\in \cA$. The general idea is that  we want to model a first-order elliptic differential operator on a noncommutative (compact) space. 

\medskip 

Of course we shall give more details soon, but let us first see some commutative  examples. 
 Let $S^1 = \mathbb{R}/\mathbb{Z}$ denote a circle and  $ \cA= C^{\infty} (S^1)$  be the algebra of smooth  functions on  this circle.  We can think of $\cA$ as the algebra of smooth periodic  functions  on the line $\mathbb{R}$ with period 1.   This algebra acts  on the Hilbert space $\cH=L^2 (S^1)$ as multiplication operators. The Dirac operator in this simple example is the operator 
$D = \frac{1}{i} \frac{d}{dx}$ and $(\cA, \cH, D)$ is the spectral triple  that represents our  circle and its geometry, including the fact that it has a perimeter equal to 1. Note that the commutator in this case is the multiplication operator
$$[D, f]= \frac{1}{i} f',$$
which is clearly  bounded.

 \medskip 
The above example can be generalized to higher-dimensional Riemannian spin manifolds. Given a spin compact Riemannian manifold $M$,  the associated spectral triple   $(\cA,\cH,D)$ is given by the algebra $\cA$ of smooth functions on $M$ acting by multiplication in the Hilbert space $\cH$ of 
$L^2$-spinors,  and the operator $D$ is the Dirac operator acting on spinors. In Section \ref{GTDirac} you can find a quick introduction to spinors and Dirac operators on a Riemannian manifold. The formula 
\begin{equation}\label{dirac distance}
d(a,b)=\,\sup\,\vert f(a)-f(b)\vert, \, \, f \   \text{such} \; \text{that}\ \Vert [D,f]\Vert\leq 1, 
\end{equation}
gives back the geodesic distance  in a Kantorovich 
dual manner. 

\medskip 

There are many examples of spectral shapes  that are not manifolds. For a simple  commutative example,  let us 
 consider the  spectral triple \((\mathcal{A}, \mathcal{H}, D)\) associated with a two-point space, where
\begin{itemize}
  \item \(\mathcal{A} = \mathbb{C} \oplus \mathbb{C}\), the algebra of complex-valued functions on two points.
  \item \(\mathcal{H} = \mathbb{C}^2\), a Hilbert space with the representation:
  \[
  \pi(a_1, a_2) = \begin{pmatrix}
  a_1 & 0 \\
  0 & a_2
  \end{pmatrix}.
  \]
  \item The Dirac operator \(D\) is defined by:
  \[
  D = \begin{pmatrix}
  0 & m \\
  \overline{m} & 0
  \end{pmatrix}, \quad m \in \mathbb{C}^*.
  \]
\end{itemize}

Let \(\varphi_1, \varphi_2\) be the pure states on \(\mathcal{A}\), corresponding to evaluation at the two points. 
The  distance formula \eqref{dirac distance1} below gives:
\[
d(\varphi_1, \varphi_2) = \sup \{ |\varphi_1(a) - \varphi_2(a)| : a \in \mathcal{A}, \| [D, \pi(a)] \| \leq 1 \}.
\]
Let \(a = (a_1, a_2)\). Then:
\[
[D, \pi(a)] = \begin{pmatrix}
0 & (a_2 - a_1) m \\
(a_1 - a_2) \overline{m} & 0
\end{pmatrix}, 
\]
so that:
\[
\|[D, \pi(a)]\| = |a_1 - a_2| \cdot |m|.
\]
The condition \(\| [D, \pi(a)] \| \leq 1\) becomes:
\[
|a_1 - a_2| \leq \frac{1}{|m|}.
\]
Thus, the supremum of \(|a_1 - a_2|\) under this constraint is attained when equality holds, and we find:
\[
d(\varphi_1, \varphi_2) = \frac{1}{|m|}.
\]
This simple example of a spectral shape over a two-point space provides an explicit computation of the  distance formula, illustrating how noncommutative geometry generalizes the classical notion of metric space.

\medskip 

The word  \textit{spectral} in \textit{spectral shape}  can be understood in two ways.   The straightforward one is the well-known Gelfand duality between a  locally compact Hausdorff  space and its algebra of complex-valued continuous functions vanishing at infinity. This we already explained in an earlier chapter. As we saw there, Gelfand duality is a foundation stone for noncommutative spaces. But it is all about topological  spaces, and no metric information can be encoded in terms of it. The deeper one is the full reconstruction of the geometry from the spectrum of  the Dirac operator $D$  and the relative position in Hilbert space (the $\cH$ of the spectral triple) of the two von Neumann algebras given on the one hand by the weak closure (double commutant) of the algebra $\cA$ (the $\cA$ of the spectral triple) and on the other hand by  the functions $f(D)$ of the operator $D$.\endnote{One recovers the algebra of smooth functions from the von Neumann algebra of measurable ones  as those measurable functions which preserve the intersection of domains of powers of $D$. One then gets the topological space as the Gelfand spectrum of the norm closure of the algebra of smooth functions; one also gets its smooth structure, its Riemannian metric,  etc.  See: Connes, A. (2013).  ``On the spectral characterization of manifolds." Journal of Noncommutative Geometry, 7(1), 1–82. This paper provides the details of the  {\it Reconstruction Theorem}, characterizing commutative spaces   associated with compact Riemannian spin manifolds.}

\medskip

The great advantage of the new paradigm is that \eqref{dirac distance} continues to make sense for spaces which are no longer arcwise connected and works equally well for discrete or fractal spaces. Moreover the paradigm does not make use of the commutativity of $\cA$. When $\cA$ is noncommutative the evaluation $f(a)$ of $f\in\cA$ at a point $a$ no longer makes sense, but the formula \eqref{dirac distance} still makes sense and measures the distance between states\endnote{The pure states are the extreme points of the space of states on $\cA$. In quantum mechanics they play the role of the points of the classical phase space. They are endowed with the natural equivalence relation defined by the unitary equivalence of the associated irreducible representations. The space of equivalence classes of pure states is typically a noncommutative space except in the easy type I situation.} on $\cA$, \ie positive linear forms $\phi:\cA\to \C$, normalized by $\phi(1)=1$. The formula measures the distance between 
states as follows:
\begin{equation}\label{dirac distance1}
d(\phi,\psi)=\,\sup\,\vert \phi(f)-\psi(f)\vert,  \quad \quad f \ \text{such} \; \text{that}\ \Vert [D,f]\Vert\leq 1.
\end{equation}
%The new spectral paradigm of geometry extends the Riemannian paradigm and 
 %we shall explain later in this chapter to what  extent it allows one to go further in the query of Riemann on the  geometric paradigm of space in the %infinitely small. Here ``space" is the space in which we live in as Riemann had in mind for applications of his geometry, or even the general notion %of space in mathematics.  The new paradigm ensures that the line element does  encapsulate all the binding forces known so far
%and is flexible enough to follow the inward bound quest of the geometric structure of space  in microscopic distances. 

\medskip 

Let us see what distinguishes Riemannian manifolds  among the much larger class of all metric spaces.

\begin{itemize}
\item  They are general enough to include numerous examples
ranging from non-Euclidean geometries  and submanifolds of Euclidean spaces  to spaces that are of interest in theoretical physics.  
\item  They are special enough to deserve the name
geometry, since, as they are determined by local data, all the tools
of differential and integral calculus are available to analyze them.
\end{itemize}
The much larger class of spectral shapes still enjoys these two  features  and  even more. 
For the record, let us give a more formal definition of a spectral triple. 

\medskip 
A {\it spectral triple} \((\mathcal{A}, \mathcal{H}, D)\) consists of the following data:
\begin{itemize}
    \item {\it Algebra} \(\mathcal{A}\): A (typically) \textit{unital} \(^*\)-algebra \(\mathcal{A}\) of bounded operators acting on a Hilbert space \(\mathcal{H}\). This algebra serves as the ``coordinate algebra" of the underlying space.
    \item {\it Hilbert space} \(\mathcal{H}\): A Hilbert space on which \(\mathcal{A}\) is represented by bounded operators, acting as the space of square-integrable sections, generalizing \(L^2\) functions or spinors on a manifold.
    \item {\it Dirac operator} \(D\): A (typically unbounded) selfadjoint operator \(D\) on \(\mathcal{H}\) which plays the role of the inverse of the line  element
\begin{equation}
ds= D^{-1},\label{dsD}
\end{equation}
satisfying:
    \begin{itemize}
        \item \(D\) has compact resolvent, meaning \((D - \lambda)^{-1}\) is compact for \(\lambda \notin \mathbb{R}\),
        \item for each \(a \in \mathcal{A}\) we require \(a \operatorname{Dom}(D) \subseteq \operatorname{Dom}(D)\) and the commutator \([D, a]\) on this domain to extend to a bounded operator on \(\mathcal{H}\).
    \end{itemize}
\end{itemize}
The spectrum of \(D\) provides information analogous to that provided by the spectrum of a Dirac operator  on a smooth spin manifold.

\medskip

To fully encode the structure of a spin manifold in spectral terms, the notion of a spectral triple must be refined. This leads to the concept of a 
{\it real spectral triple} $ (\mathcal{A}, \mathcal{H}, D; J, \gamma)$, 
which incorporates additional structures essential for capturing spin geometry; we list them below: 
\begin{itemize}
    \item  {\it Real structure} \(J\): An anti-unitary operator on \(\mathcal{H}\), satisfying $J^2=\varepsilon\in\{\pm1\}$ and:
    \begin{itemize}
        \item \textit{Order 0:} $\left[a, J b J^{-1}\right]=0, \quad \forall a, b \in \mathcal{A},$
        \item \textit{Order 1:} $\left[[D, a], J b J^{-1}\right]=0, \quad \forall a, b \in \mathcal{A}$.
          \end{itemize}

    \item {\it Chirality operator} \(\gamma\) (for even dimension): A selfadjoint unitary operator on \(\mathcal{H}\) satisfying:
    \begin{itemize}
        \item \(\gamma^2 = 1\),
        \item \(\gamma D = -D \gamma\),
        \item \(\gamma a = a \gamma\) for all \(a \in \mathcal{A}\).
    \end{itemize}
\end{itemize}

  Let us summarize the different roles played by the  operator $J$  in mathematics and physics in the following list:
\begin{itemize}
\item In physics $J$ is the charge conjugation operator.
\item In operator algebra theory  it is deeply related  to Tomita's $J$ operator which conjugates the algebra
with its commutant. The basic relation always satisfied is Tomita's relation:
$$
[a,b^{\rm op}]=0\qqq a,  b \in\mathcal{A}, \, \, b^{\rm op}:= Jb^*J^{-1}.
$$
\item In $KO$-homology, one obtains a $KO$-homology cycle for the algebra 
$\cA\otimes \cA^{\rm op}$
and an intersection form:
$$
K(\cA)\otimes K(\cA)\to \Z, \  e\otimes f \mapsto {\rm Index}(D_{e\otimes f}).
$$
\end{itemize}

The chirality operator \(\gamma\) helps to distinguish between even and odd dimensions, acting as a grading on \(\mathcal{H}\).    The following conditions define the \textit{\( KO \)-dimension} \(\mathbf{n} \mod 8\) of the spectral triple, classifying the behavior of \(J\) in relation to \(D\), by the three signs $\varepsilon,\varepsilon^{\prime
},\varepsilon^{\prime\prime}\in\{\pm1\}$, such that
$$
J^2=\varepsilon\,, \ DJ=\varepsilon^{\prime}JD,\quad
J\,\gamma=\varepsilon^{\prime\prime }\gamma J.
$$
 The values of the three signs $\varepsilon,\varepsilon^{\prime
},\varepsilon^{\prime\prime}$ depend only, in the classical case of spin
manifolds, upon the value of the dimension $n$ modulo $8$ and are given in the
following table:

\medskip 

\begin{center}
 \begin{tabular}
[c]{|c|rrrrrrrr|}\hline \textbf{n } & 0 & 1 & 2 & 3 & 4 & 5 & 6 &
7\\\hline\hline
$\varepsilon$ & 1 & 1 & $-1$ & $-1$ & $-1$ & $-1$ & 1 & 1\\
$\varepsilon^{\prime}$ & 1 & $-1$ & 1 & 1 & 1 & $-1$ & 1 & 1\\
$\varepsilon^{\prime\prime}$ & 1 &  & $-1$ &  & 1 &  & $-1$ & \\\hline
\end{tabular}
\end{center}

\medskip 
The integer {\bf n} modulo 8 in the above table is called the $KO$-dimension.
This setup allows \((\mathcal{A}, \mathcal{H}, D; J, \gamma)\) to encode both the geometry and symmetry of the space, with applications to gauge theories and models of spacetime in noncommutative geometry.

\subsection*{The classic example}
A classic example of a real spectral triple  arises  from the Dirac operator on a compact spin Riemannian manifold \((M, g)\).  Let us recall its ingredients. 
The spin structure allows the construction of the \emph{spinor bundle} \( S \to M \), a complex vector bundle associated to the spin frame bundle \( \mathrm{Spin}(M) \) via a spin representation \( \rho \):
\[
S = \mathrm{Spin}(M) \times_\rho \Sigma_n,
\]
where \( \Sigma_n \) is the spinor space for \( \mathrm{Cl}(n) \), the Clifford algebra of \( \mathbb{R}^n \).
There exists a bundle map called \emph{Clifford multiplication}:
\[
c: TM \otimes S \to S,
\]
such that for any tangent vector \( X \in TM \), the action satisfies
\[
c(X)^2 = -|X|^2 \cdot \mathrm{Id}_S.
\]
The Levi-Civita connection on \( TM \) lifts to a unique compatible \emph{spin connection} \( \nabla \) on \( S \), satisfying the Leibniz-type rule:
\[
\nabla_X (c(Y)\psi) = c(\nabla_X Y)\psi + c(Y)\nabla_X \psi,
\]
for all vector fields \( X, Y \) and spinor fields \( \psi \in \Gamma(S) \).
The \emph{Dirac operator} \( D \) (also written \( \slashed{D} \)) is defined as the composition of the spin connection and Clifford multiplication:
\[
D = \sum_{i=1}^n c(e_i)\nabla_{e_i},
\]
where \( \{e_i\} \) is any local orthonormal frame of the tangent bundle \( TM \).
The Dirac operator provides the data for a canonical \emph{spectral triple} \( (\mathcal{A}, \mathcal{H}, D) \) associated with \( M \), defined as follows:

\begin{itemize}
    \item {\it Algebra:} \( \mathcal{A} = C^\infty(M) \), acting on spinors by pointwise multiplication.
    \item {\it Hilbert space:} \( \mathcal{H} = L^2(M, S) \), the Hilbert space of square-integrable spinor fields.
    \item {\it Dirac operator:} The first-order elliptic differential operator \( D \) as defined above.
\item {\it Real structure \(J\):} The real structure \(J\) is an anti-unitary operator on \(\mathcal{H}\), representing charge conjugation. For spinors, \(J\) satisfies \(J^2 = \pm 1\), depending on the dimension modulo 8 of the manifold \(M\). It also satisfies the commutation properties:
    \[
    J D = \pm D J \quad \text{and} \quad J a J^{-1} \in \mathcal{A} \text{ for all } a \in \mathcal{A}.
    \]
    The sign in \(J D = \pm D J\) depends on the dimension of \(M\).
    \item {\it Chirality operator \(\gamma\):} When the dimension of \(M\) is even, we have a chirality operator \(\gamma\) on \(\mathcal{H}\), which provides a grading on the Hilbert space. The operator \(\gamma\) is a selfadjoint unitary satisfying:
    \[
    \gamma^2 = 1, \quad \gamma D = -D \gamma, \quad \text{and} \quad \gamma a = a \gamma \text{ for all } a \in \mathcal{A}.
    \]
    This operator splits the Hilbert space \(\mathcal{H}\) into positive and negative chirality spinors, and \(\gamma\) commutes with functions in \(\mathcal{A}\).
\end{itemize}
This spectral shape  encodes the full Riemannian geometry of \( M \):
\begin{itemize}
    \item The metric can be recovered from the spectral triple.
    \item The differential structure is encoded in the commutators \( [D, f] \), which are bounded for all \( f \in C^\infty(M) \).
    \item If \( M \) is even-dimensional, there exists a grading operator \( \gamma \) (chirality), making the spectral triple  \emph{even}.
\end{itemize}
The distance function on \( M \) can be recovered using Connes's formula:
\[
d(x, y) = \sup \left\{ |f(x) - f(y)| : f \in C^\infty(M), \, \|[D, f]\| \leq 1 \right\}.
\]

Now for a general spectral triple $(\mathcal{A}, \mathcal{H}, D)$,  the  formula 
\begin{equation}
d(\varphi_1 ,\varphi_2) = \text{sup}  \{ \vert \varphi_1 (a) -
\varphi_2 (a) \vert \ ;
\ a\in \mathcal{A} \ , \ \Vert [D,a]\Vert \leq 1 \} 
\end{equation}
defines a metric on the state space of the algebra $\cA$  and shows in what sense the Dirac operator is the inverse of the line element embodied in the formula $ ds =D^{-1}.$

 \section{Gauge  fields and the Standard Model}

\begin{quote}
{\it ``In 1975, impressed with the fact that gauge fields are connections on fiber bundles, I drove to the house of Shiing-Shen Chern in El Cerrito, near Berkeley. (I had taken courses with him in the early 1940s when he was a young professor and I an undergraduate student at the National Southwest Associated University in Kunming, China. That was before fiber bundles had become important in differential geometry and before Chern had made history with his contributions to the generalized Gauss–Bonnet theorem and the Chern classes.) We had much to talk about: friends, relatives, China. When our conversation turned to fiber bundles, I told him that I had finally learned from Jim Simons the beauty of fiber-bundle theory and the profound Chern-Weil theorem. I said I found it amazing that gauge fields are exactly connections on fiber bundles, which the mathematicians developed without reference to the physical world. I added ‘this is both thrilling and puzzling, since you mathematicians dreamed up these concepts out of nowhere.’ He immediately protested, `No, no. These concepts were not dreamed up. They were natural and real.'"}\\
--- C. N. Yang
\end{quote}

There is of course a lot to be said about the above exchange between Yang and Chern in the context of the relation between physics and mathematics, but we shall refrain from doing that and will restrict ourselves to the  technical part of this  beautiful story. In fact 
the story of fiber bundles and Yang-Mills theory is a fascinating tale of independent development in mathematics and physics that ultimately converged into a unified framework. It exemplifies the profound interplay between abstract mathematical concepts and physical theories.  
The mathematical foundations of fiber bundles, connections, and curvature were established in the first half of the 20th century. Key contributors include:

\begin{itemize}
    \item {Élie Cartan} (early 20th century): Introduced differential forms and the modern notion of a connection in the theory of Lie groups, laying the groundwork for understanding curvature as a local invariant.
    \item {Hermann Weyl} (1918): Proposed a gauge theory to unify gravity and electromagnetism. Although his attempt failed, it inspired the later development of gauge theory.
    \item {Charles Ehresmann} (1940s--1950s): Formalized fiber bundles, providing a rigorous framework for describing spaces locally modeled on simpler structures.
    \item {Shiing-Shen Chern} (1940s--1950s): Connected the curvature of a fiber bundle to topological invariants through Chern-Weil theory.
\end{itemize}
By the 1950s, fiber bundles and connections were understood as tools to describe spaces with local triviality and global complexity, with curvature capturing the essence of this complexity.  
In parallel, physicists developed gauge theories to describe fundamental forces:

\begin{itemize}
    \item {Chen Ning Yang and Robert Mills} (1953-1954): Introduced Yang-Mills theory, generalizing the abelian gauge symmetry of electromagnetism to 
non-abelian groups\footnote{Yang, C. N., and  Mills, R. L. (1954). {\it Conservation of Isotopic Spin and Isotopic Gauge Invariance.} Physical Review, 96(1), 191–195.}.  As we explain below, some 20 years later it was found independently,  by Yang himself,  that  gauge fields are  analogous to connections on a fiber bundle, and the field strength 
can be  geometrically  understood as the curvature of that  connection.
    \item {The Standard Model} (1960s--1970s): Glashow,  Salam, and Weinberg used Yang-Mills theory to unify the weak nuclear and electromagnetic forces, forming the backbone of the Standard Model of particle physics.
\end{itemize}

While teaching a course on the general theory of relativity at Stony Brook University, C. N. Yang (1922-2025), a Nobel laureate\footnote{Nobel Prize in Physics in 1957, jointly with T. D. Lee, for their work on parity violation.},  noticed in the late 1960s a striking resemblance between the Riemann curvature tensor
$$ R (X, Y) = [\nabla_X,    \nabla_Y]  - \nabla_{[X, Y]} $$ 
and the equation for the field strength
$$F= dA + A\wedge A,$$
which he and Robert Mills had defined in 1954 as a fundamental ingredient of  the Yang-Mills action functional.   Yang thought this similarity could not be accidental.
In the early 1970s, he approached Jim Simons, a geometer   in the mathematics department, to discuss this observation. Simons confirmed that what Yang referred to as field strength in physics is known in mathematics as the curvature of a fiber bundle. The Riemann curvature tensor is a specific case, applicable to tangent bundles. It was astonishing that this connection had not been widely recognized by physicists earlier. This insight of Yang and Simons   brought up and displayed  the deep interplay between differential geometry and gauge theory. Yang went on to develop, jointly with T. T. Wu,  a dictionary bridging Yang-Mills theory and differential geometry of fiber bundles. 
By establishing a clear correspondence between the structures in differential geometry and Yang-Mills theory, the Wu-Yang dictionary has significantly enriched both fields. 
The key concepts in the Wu-Yang dictionary are as follows: 

\begin{enumerate}
\item Spacetime and Lorentz invariance\\
All matter, particles and forces between them,  is described by fields. Fields are sections of a bundle over the spacetime. The spacetime of the Standard Model  is the  Minkowski space $\mathbb{R}^4$  with its Lorentzian flat metric. The Poincar\'e group acts as the group of isometries of the  spacetime and the whole theory should be invariant under the  action of the Poincar\'e group, or at least its connected component of the identity (relativistic invariance).

\item Gauge fields, connections, and  matter fields\\
   In Yang-Mills theory, gauge fields describe the interactions between particles. Mathematically, these gauge fields correspond to connections on principal bundles. A connection provides a way to differentiate sections of a fiber bundle along vector  fields on  a manifold, and  it defines how   sections  can be  transported parallel to themselves. Matter fields  are sections of a vector bundle over the spacetime. This vector bundle is usually induced through a representation of the gauge group as the associated bundle of the principal bundle. 

\item Field strength and curvature\\
   The field strength $F$  in Yang-Mills theory is defined  as  \(F = dA + A\wedge A\), where \(A\) is the gauge potential. Mathematically it measures the noncommutativity of the covariant derivative  and defines  the curvature of  the  connection  $A$ in differential geometry.

\item Parallel transport and Wilson loops\\
    Parallel transport in geometry describes how  sections of a fiber bundle  are moved along curves in a manifold while maintaining their direction relative to the connection. In Yang-Mills theory, the Wilson loop is a gauge-invariant observable that measures the phase change of a particle moving along a closed loop, corresponding to the holonomy of the connection around the loop.
\end{enumerate}

\begin{figure}[H]
\begin{center}
{\small
\begin{tabular}{p{0.43\textwidth}p{0.47\textwidth}}
\hline\hline
\rule{0pt}{2.6ex}Gauge field terminology & Bundle terminology\\[0.5ex]
\hline
\rule{0pt}{2.6ex}gauge (or global gauge) & principal coordinate bundle\\
gauge type & principal fiber bundle\\
gauge potential $b_\mu^k$ & connection on a principal fiber bundle\\
$S_{ba}$ (see Sec.~V of the paper) & transition function\\
phase factor $\Phi_{QP}$ & parallel displacement\\
field strength $f_{\mu\nu}^k$ & curvature\\
source$^{a}$ $J_\mu^K$ & ?\\
electromagnetism & connection on a $U_1(1)$ bundle\\
isotopic spin gauge field & connection on a $SU_2$ bundle\\
Dirac's monopole quantization & classification of $U_1(1)$ bundle according to first Chern class\\
electromagnetism without monopole & connection on a trivial $U_1(1)$ bundle\\
electromagnetism with monopole & connection on a nontrivial $U_1(1)$ bundle\\[0.5ex]
\hline\hline
\multicolumn{2}{p{0.92\textwidth}}{\rule{0pt}{2.6ex}\footnotesize $^{a}$ I.e., electric source. This is the generalization of the concept of electric charges and currents.}
\end{tabular}}
\end{center}
\caption{Wu-Yang 1975 dictionary: electromagnetism and $U(1)$-bundle theory. Notice that, curiously, the  analogue  for  the source term  $J$ is missing in the table! Retyped from Table I (``Translation of terminology'') of T.~T.~Wu and C.~N.~Yang, {\it Concept of nonintegrable phase factors and global formulation of gauge fields}, Phys. Rev. D 12 (1975), 3845--3857.}
\label{fig:wuyang}
\end{figure}

C. N. Yang was unquestionably one of the finest minds in twentieth-century theoretical physics, a thinker whose work reshaped the modern understanding of gauge fields and symmetry. This makes his remarks about mathematics all the more striking. Reflecting on the opacity and difficulty of the subject, he once quipped:
\begin{quote}
{\it ``There are only two kinds of modern mathematics books---those you cannot read beyond the first page
and those you cannot read beyond the first sentence."}\footnote{Quoted in B.~Devine and J.~E.~Cohen, {\it Absolute Zero Gravity: Science Jokes, Quotes, and Anecdotes}, Simon \& Schuster, New York, 1992, p.~51.}
\end{quote}
It is a joke, but a revealing one: even great physicists feel the austere barrier of mathematical formality, and yet they depend on it. Yang’s observation captures both the severity and the peculiar allure of mathematics: difficult to enter, but endlessly compelling once one is inside.

\medskip

Now let us discuss the Standard Model of particle physics. The Standard Model  is one of the most successful theories in science, providing a comprehensive framework for understanding the fundamental particles and their interactions. Developed in the latter half of the 20th century, it describes how elementary particles such as quarks, leptons, and gauge bosons interact through fundamental forces, except gravity. Like many theories  of  modern physics, the Standard Model starts with a classical component consisting in describing the fields involved and the interactions  between them through a Lagrangian density, and then the whole setting must be quantized, either through canonical quantization or path integral quantization \`{a} la Feynman. Our goal in this section and the next is to give a brief  account  of the classical part  of the Standard Model and how  noncommutative geometry unravels its deeper aspects.

\medskip 
\medskip 

\begin{figure}[H]
\centering
\includegraphics[width=0.85\textwidth]{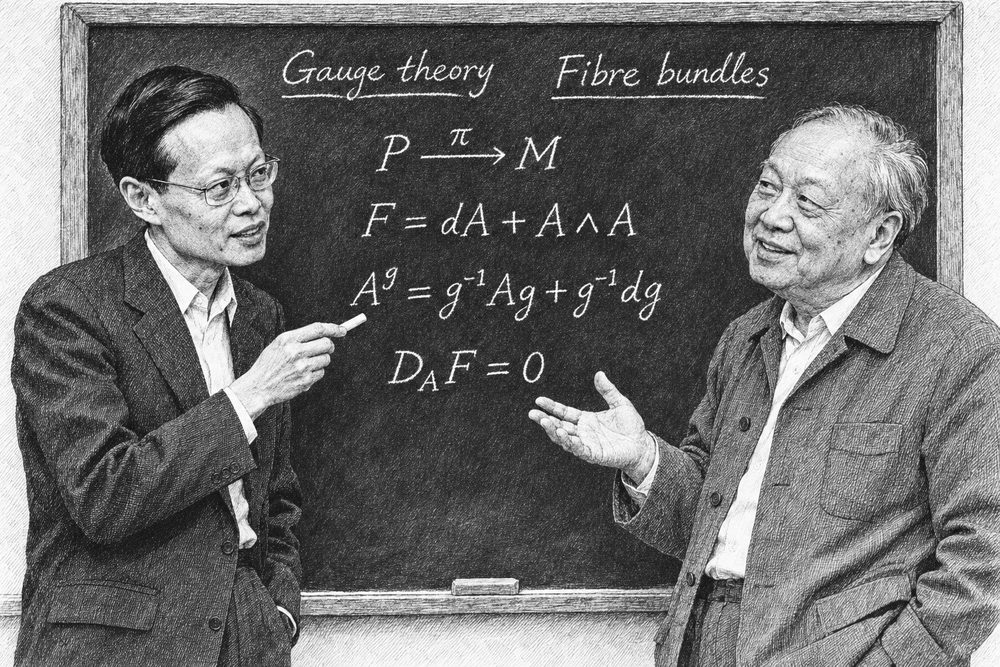}
\caption{An artistic rendering of a discussion between C. N. Yang and S. S. Chern on gauge theory and fiber bundles.}
\label{fig:chernyang} 
\end{figure}

\noindent {\bf Group theory and symmetry principles}
\medskip 

At the heart of the Standard Model lies a certain group, which provides a mathematical framework for understanding internal symmetries of elementary particles. The Standard Model is based on the gauge group
$$ SU(3)_C \times SU(2)_L \times U(1)_Y. $$

\begin{itemize}
    \item \textbf{\boldmath\(SU(3)_C\)}: Describes the strong interaction, governed by the theory of quantum chromodynamics (QCD). It involves eight gluons mediating the forces between quarks and gluons, with quarks coming in three ``colors."
    
    \item \textbf{\boldmath\(SU(2)_L \times U(1)_Y\)}: Describes the electroweak interaction, a unification of the weak force and electromagnetism. \(SU(2)_L\) is associated with the weak isospin and involves three gauge bosons, while \(U(1)_Y\) is related to hypercharge and involves the B boson; after symmetry breaking these give W$^+$, W$^-$ and, as mixtures of the third one with the B boson, Z$^0$ and the photon. The Higgs mechanism breaks this symmetry down to \(U(1)_{EM}\), giving mass to the W and Z bosons and leaving the photon massless.
\end{itemize}

\medskip 
{\bf Lagrangian formalism}

\medskip 

The dynamics of the Standard Model are encoded in its Lagrangian density, a mathematical function that describes the kinetic and potential energies of the fields involved. The Lagrangian density of the Standard Model can be broken down into several parts:

\begin{itemize}
    \item \textbf{Kinetic terms}: Describe the propagation of particles. For example, the kinetic term for a fermion field \(\psi\) is 
    \[
    \bar{\psi} i\gamma^\mu D_\mu \psi,
    \]
    where \(\gamma^\mu\) are the gamma matrices and \(D_\mu\) is the covariant derivative.
    
    \item \textbf{Gauge interaction terms}: Describe interactions between the gauge fields and matter fields. The covariant derivative \(D_\mu\) ensures invariance under local gauge transformations, incorporating the gauge fields.
    
    \item \textbf{Higgs mechanism}: Introduces the Higgs field \(\phi\) and its potential \(V(\phi)\). The spontaneous symmetry breaking of the Higgs field gives mass to the W and Z bosons. The Higgs mechanism is described by the term 
    \[
    \left| D_\mu \phi \right|^2 - V(\phi),
    \]
    where \(V(\phi)\) is typically a quartic potential.
    
    \item \textbf{Yukawa interactions}: Describe the interactions between the Higgs field and fermions, giving mass to the fermions after symmetry breaking. These are given by terms like 
    \[
    y_f \bar{\psi}_L \phi \psi_R,
    \]
    where \(y_f\) are the Yukawa couplings.
\end{itemize}

  \begin{figure}[H]
\begin{center}
\includegraphics[scale=0.2]{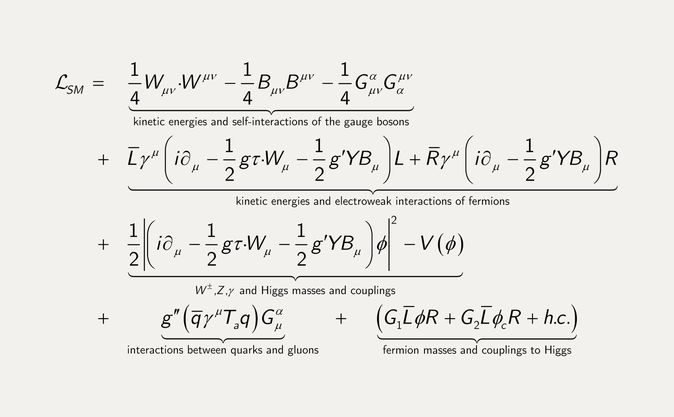}
\end{center}
\caption{ The Lagrangian of the Standard  Model in one picture (the first term should read $-\frac14 W_{\mu\nu}\cdot W^{\mu\nu}$, and $T_a$ should read $T_\alpha$).}\label{SMLag}
\end{figure}

The Standard  Model has been extensively validated by experiments, with predictions matching observed data to a high degree of precision. Notable discoveries include the W and Z vector bosons in 1983 and the Higgs boson in 2012, which confirmed the mechanism of electroweak symmetry breaking. Despite its success, the Standard Model is not complete:
\begin{itemize}
    \item Neutrino masses: The Standard Model initially predicted massless neutrinos, but experiments have shown that neutrinos have mass.
     \item Dark matter and dark energy: The Standard Model does not account for these phenomena, which constitute most of the universe's mass-energy content.
     \item Gravity: The Standard Model does not incorporate gravity, which is described by general relativity.
\end{itemize}

To summarize, the Standard Model is a triumph of modern physics, elegantly combining group theory, quantum field theory, and symmetry principles to describe the fundamental forces and particles of nature. While it is remarkably successful, ongoing research seeks to address its limitations and uncover a more comprehensive theory that includes gravity and explains dark matter and dark energy. The interplay between theoretical developments and experimental discoveries continues to drive the advancement of our understanding of the universe at its most fundamental level.

\section{The fine structure of spacetime}

A central conceptual aspect of the noncommutative approach is the realization that gauge bosons are not external fields artificially added to spacetime, but rather arise intrinsically as the \emph{inner fluctuations} of the metric. In the joint work of A.~Chamseddine, A.~Connes and W.~D. van Suijlekom,
\emph{Inner Fluctuations in Noncommutative Geometry without the First Order Condition}, 
 J. Geom. Phys. 73 (2013),  a rigorous, structural understanding of this phenomenon, which we shall describe here in a conceptually transparent manner,  was obtained.

\medskip

To fully realize Riemann's vision that the inverse line element $D$ should embody all the forces of nature, it is imperative that we do not artificially segregate gravity from the gauge interactions. In the traditional geometrization of physics, gravity dictates the metric of the manifold, while gauge forces are relegated to connections on a principal bundle. In the noncommutative geometry (NCG) framework, $D$ encapsulates both forces in a unified manner: the gauge bosons appear as inner fluctuations of the metric, forming an inseparable part of the geometry itself.

\medskip

Ignoring for a moment the important nuances introduced by the real structure $J$, the inner fluctuations of the metric were originally defined via the additive transformation:
\begin{equation}
    D \longmapsto D + A, \qquad A = \sum a_j [D, b_j], \qquad a_j, b_j \in \cA, \quad A = A^*.
\end{equation}

\medskip

This formula perfectly mimics the way classical gauge bosons appear as matrix-valued one-forms. The profound consequence of this substitution is that applying the spectral action to the fluctuated operator $D+A$ delivers the full Einstein-Yang-Mills action, seamlessly combining gravity with matter. Furthermore, gauge invariance becomes mathematically transparent: an inner fluctuation generated by a unitary element $u \in \cA$ (where $A = u[D, u^*]$) simply results in the unitary conjugation $D \mapsto uDu^*$, which leaves the spectral action invariant.

\medskip

An equally crucial realization, which emerged very early in the development of the theory, is that as soon as one considers the product of an ordinary continuous manifold by a finite space of the simplest nature (such as a two-point space), these inner fluctuations automatically generate the Higgs field. The spectral action then yields the precise quartic potential required for the Brout-Englert-Higgs mechanism. In this picture, the inverse line element $D_F$ for the finite space $F$ is exactly the Yukawa coupling matrix, which thus acquires a profound geometric meaning as the metric of the internal space.

\medskip

The major breakthrough in the above joint work  was the discovery that these inner fluctuations are not merely ad hoc additive shifts, but arise from the canonical action of a \emph{semigroup} $\pert(\cA)$ on the space of metrics. This semigroup depends only on the algebra $\cA$ and acts as a natural extension of the unitary group. It is defined as the space of self-conjugate, normalized elements:
\begin{equation}
    \pert(\cA) := \left\{ A = \sum a_j \otimes b_j^{\rm op} \in \cA \otimes \cA^{\rm op} \;\middle|\; \sum a_j b_j = 1, \ \theta(A) = A \right\}
\end{equation}
where $\theta$ is the anti-linear automorphism of the algebra $\cA \otimes \cA^{\rm op}$ given by:
\begin{equation}
    \theta \left( \sum a_j \otimes b_j^{\rm op} \right) = \sum b_j^* \otimes a_j^{*\rm op}.
\end{equation}
The composition law in $\pert(\cA)$ is simply the product in the algebra $\cA \otimes \cA^{\rm op}$. For any $A = \sum a_j \otimes b_j^{\rm op} \in \pert(\cA)$, the action of this semigroup on the metric $D$ is given multiplicatively by:
\begin{equation}
    D \longmapsto D' = \,^{A}\!D := \sum a_j D b_j.
\end{equation}
The transitivity of inner fluctuations is then an immediate consequence of the semigroup representation: $^{A'}\!(^{A}D) = \,^{(A'A)}\!D$.

\medskip 

What makes this semigroup formulation truly remarkable is its behavior in the ``real case'' (see Section \ref{SSSection}), where the geometry is equipped with the anti-unitary operator $J$. Previously, inner fluctuations in the real case were constrained by the ``order-one'' condition (the requirement that $[[D, a], JbJ^{-1}] = 0$). The semigroup approach allows us to generate inner fluctuations \emph{without} imposing this restrictive hypothesis. 

\medskip

To achieve this, one replaces the algebra $\cA$ with the finer algebra $\cB = \cA \otimes \hat{\cA}$, where the conjugate algebra $\hat{\cA}$ acts on the Hilbert space via $\hat{a} = J a J^{-1}$ for $a \in \cA$. Because the actions of $\cA$ and $\hat{\cA}$ commute, $\cB$ acts on the Hilbert space. One then defines a canonical semigroup homomorphism $\mu: \pert(\cA) \to \pert(\cB)$ by:
\begin{equation}
    \mu(A) = A \otimes \hat{A} \in (\cA \otimes \hat{\cA}) \otimes (\cA \otimes \hat{\cA})^{\rm op}.
\end{equation}
Applying this homomorphism yields the inner fluctuations for the real case, which now take the expanded form:
\begin{equation}
    D \longmapsto D' := D + A_{(1)} + \widetilde{A}_{(1)} + A_{(2)}
\end{equation}
where, using $A = \sum a_i \otimes b_i^{\rm op}$ as above, the terms are explicitly given by:
\begin{align}
    A_{(1)} &= \sum_{i} a_i [D, b_i], \\
    \widetilde{A}_{(1)} &= \sum_{i} \hat{a}_i [D, \hat{b}_i], \\
    A_{(2)} &= \sum_{i,j} \hat{a}_i a_j \big[ [D, b_j], \hat{b}_i \big] = \sum_{i} \hat{a}_i [A_{(1)}, \hat{b}_i].
\end{align}
The emergence of the new quadratic term $A_{(2)}$ is of paramount physical importance. While $A_{(2)}$ vanishes when the order-one condition is strictly fulfilled, it survives in the general case.

\medskip 

This conceptual liberation from the order-one condition allowed A.~Chamseddine, A.~Connes and W.~D. van Suijlekom\endnote{A.~Chamseddine, A.~Connes and W.~D. van Suijlekom,
\emph{Inner Fluctuations in Noncommutative Geometry without the First Order Condition.} 
 J. Geom. Phys. 73 (2013) 222. \newline
 A.~Chamseddine, A.~Connes and W.~D. van Suijlekom,
\emph{Beyond the Spectral Standard Model: Emergence of Pati-Salam Unification.} JHEP 11 (2013) 132.\newline
A.~Chamseddine, A.~Connes and W.~D. van Suijlekom,
\emph{Grand Unification in the Spectral Pati-Salam Model}. JHEP 11 (2015) 011.
} to compute the inner fluctuations for the natural extension of the Standard Model, derived from the classification\endnote{A.~Chamseddine, A.~Connes, {\em Why the Standard
Model}, J. Geom. Phys. 58 (2008) 38-47.\newline
 A.~Chamseddine, A.~Connes, {\em Conceptual Explanation for the Algebra in the Noncommutative Approach to the Standard Model} (preprint title {\em A Dress for SM the
Beggar}), Phys. Rev. Lett. 99 (2007) 191601.} of irreducible finite geometries of $KO$-dimension 6. The quadratic term $A_{(2)}$ provides the scalar fields that break the Pati-Salam symmetry of this extension down to that of the Standard Model. Moreover this geometrically mandated Pati-Salam model successfully yields a natural and precise unification of the gauge couplings.

\medskip

The search  to uncover the fine structure of spacetime as revealed by noncommutative geometry first followed a bottom-up approach, whereby the known spectrum of fermionic particles informs the geometric data that defines spacetime itself. This method involves a dynamic interplay with experimental findings. Initially, the experimental observation of neutrino oscillations presented a challenge, as it appeared incompatible with early noncommutative geometry models.  Setting the $KO$-dimension to $6$ modulo $8$, by appropriately adjusting the finite space encoding the fine structure of spacetime, accommodated both neutrino oscillations and the seesaw mechanism for small neutrino masses, while simultaneously resolving the fermion doubling problem via a combined Weyl-Majorana condition. We shall describe this bottom-up model 
in Section \ref{bottomup} as a preparation for the top-down geometric model described in Section  \ref{emerging}.

\medskip

When dealing with the spectral action, there are two pitfalls: one is mathematical and one is from physics.

\begin{itemize}
\item The first pitfall is the great difficulty of the computations of the spectral action, including the identification of the gauge couplings,  of the Higgs field, and of the Einstein action, including the problem of obtaining the right sign for the Einstein action in the Euclidean version. This purely mathematical difficulty has been addressed in a  heroic manner by Daniel Kastler\footnote{Kastler, Daniel, Noncommutative geometry and basic physics. Geometry and quantum physics (Schladming, 1999), 131-230, Lecture Notes in Phys., 543, Springer, Berlin, 2000.} who produced a very detailed account which played quite an important role. In fact, after Daniel Kastler produced this account, Matilde Marcolli challenged Alain Connes to give all the details  of the agreement with Veltman's  detailed expression of the Lagrangian summarized in Figure \ref{SMLag}. And it is in doing this mathematical computation that he realized that the hypothesis that had been used---assuming that the $KO$-dimension of the discrete space was equal to zero---was not at all necessary, and that when one was taking this dimension to be equal to 6 modulo 8, the neutrino mixing was appearing, as well as the seesaw mechanism, which had been put in ``by hand" by physicists in order to give a very small mass to neutrinos!

\item But then the second pitfall, which is even more difficult than the mathematical computations, also appeared in the sense that it was tantalizing, after re-obtaining the Standard Model with all its details, to make  the brave assumption  that the constants which were appearing were in fact the constants taken at unification, and that one would obtain their value at our scale by running down the renormalization group. By doing that, one was obtaining a Higgs mass which was of the order of 170 GeV.  Two years after the detailed computation had been achieved, this mass was disproved by experiment in 2008. So at that time there was again a long period of discouragement as far as the validity of the model for physics was concerned, and this period lasted for about four years. During these four years, the correct Higgs mass was obtained by physicists, by experiment, and it was quite a bit smaller than 170 GeV. But in 2012 Alain Connes received an email message from his collaborator Ali Chamseddine which said, first of all, that there were three independent groups of physicists who  found a way to restore the compatibility of the known Higgs mass with an  $O(1)$ value of the Higgs quartic coupling at unification. They achieved this goal by adjoining to the Standard Model  a new scalar field, and this scalar field had to satisfy a number of conditions.  It was not of course the Higgs field, but it had to couple in a certain way with the Higgs field and essentially not couple  with the gauge fields. And then by using the renormalization group, including this scalar field, one was obtaining a good agreement. But Ali was continuing his email by saying, look, this scalar field, we had it in our theory, and in fact we published it in our joint paper in 2010, but we just ignored it in the renormalization group calculations! So after this very, very important turn was taken, the hope that the theory really has something to do with real physics was restored.
\end{itemize}

\medskip 
\subsection{The bottom-up approach to the Standard Model}\label{bottomup}

In the Connes-Chamseddine-Marcolli approach to the Standard Model, a  finite spectral shape associated to a spectral triple  
 $(\mathcal{A}_F, \mathcal{H}_F, D_F)$ is used to encode the internal space of the Standard Model gauge group and its particle content.
This provides  a model for the internal symmetries of the Standard Model, including the Higgs field, via the inner fluctuations of the Dirac operator in the product geometry as we explain now. 
The algebra $\mathcal{A}_F$ is given by:
\[
\mathcal{A}_F = \mathbb{C} \oplus \mathbb{H} \oplus M_3(\mathbb{C}),
\]
where:
\begin{itemize}
    \item $\mathbb{C}$ represents the complex numbers,
    \item $\mathbb{H}$ represents the quaternions,
    \item $M_3(\mathbb{C})$ represents the $3 \times 3$ complex matrices.
\end{itemize}
This choice of algebra $\mathcal{A}_F$ corresponds to the gauge group of the Standard Model:
\[
U(1) \times SU(2) \times SU(3).
\]

The Hilbert space $\mathcal{H}_F$ is constructed to represent the fermionic content of the Standard Model, accommodating the three generations of quarks and leptons with their respective chiralities, together with their antiparticles. For one generation, the particles span the space
\[ \mathcal{H}_{\text{left}} \oplus \mathcal{H}_{\text{right}},
\]
where $\mathcal{H}_{\text{left}}$ includes left-handed fermions (transforming as doublets under $SU(2)$) and $\mathcal{H}_{\text{right}}$ includes right-handed fermions (singlets under $SU(2)$). This space has dimension $16$, a right-handed neutrino included, so that $\mathcal{H}_F$, with the antiparticles and the three generations, has dimension $2\times 16\times 3=96$.

\medskip 

The Dirac operator $D_F$ on the finite space encodes the mass matrix for fermions and is a selfadjoint operator acting on $\mathcal{H}_F$. It takes the form:
\[
D_F = \begin{pmatrix}
0 & \mathcal{M} \\
\mathcal{M}^\dagger & 0
\end{pmatrix},
\]
where $\mathcal{M}$ is the mass matrix that includes:
\begin{itemize}
    \item Mass terms for the charged fermions,
    \item Mixing terms between quark generations (the CKM matrix). 
\end{itemize}
The matrix $\mathcal{M}$ can be decomposed as follows:
\[
\mathcal{M} = \begin{pmatrix} \mathcal{M}_l & 0 \\ 0 & \mathcal{M}_q \end{pmatrix},
\]
where:
\begin{itemize}
    \item \( \mathcal{M}_l \) is the mass matrix for leptons, typically a diagonal matrix with entries corresponding to the masses of the charged leptons $(e, \mu, \tau)$,
    \item \( \mathcal{M}_q \) is the mass matrix for quarks, which includes the CKM mixing matrix \( V_{\text{CKM}} \) for the three generations of quarks:
    \[
    \mathcal{M}_q = \begin{pmatrix} m_u & 0 \\ 0 & V_{\text{CKM}}\, m_d \end{pmatrix},
    \]
    where \( m_u, m_d \) are diagonal matrices of the up-type and down-type quark masses, respectively.
\end{itemize}
This sketch leaves out the neutrino masses, their mixing and the Majorana mass term, which the full model holds.

In this framework, the Higgs field arises from the inner fluctuations of the Dirac operator. Specifically, replacing \( D_F \) with \( D_F + A \), where \( A \) is of the form
\[
A = \sum a_i [D_F, b_i], \quad a_i, b_i \in \mathcal{A}_F,
\]
gives rise to additional components in \( D_F \) that correspond to the Higgs field. This mechanism results in the appearance of scalar fields that break symmetry in a manner consistent with the Brout-Englert-Higgs mechanism. To achieve this,
$D_F$  should be extended to the full spectral  shape  of the product geometry.
To obtain the full spectral shape for the  spacetime and the internal space,  we take the product of the finite spectral shape  $(\mathcal{A}_F, \mathcal{H}_F, D_F)$ with the canonical spectral shape  for a 4-dimensional Riemannian spin manifold $M$:
\[
\mathcal{A} = C^\infty(M) \otimes \mathcal{A}_F, \quad \mathcal{H} = L^2(M, S) \otimes \mathcal{H}_F, \quad D = \slashed{D} \otimes 1 + \gamma^5 \otimes D_F.
\]
Here:
\begin{itemize}
    \item $\slashed{D}$ is the Dirac operator on the 4-dimensional spin manifold $M$,
    \item $\gamma^5$ is the chirality operator on $M$.
\end{itemize}

We also include:
\begin{itemize}
    \item A real structure $J$ acting on $\mathcal{H}_F$, which encodes charge conjugation symmetry,
    \item A chirality operator $\gamma_F$, representing the $\mathbb{Z}_2$-grading on $\mathcal{H}_F$.
\end{itemize}
The real structure $J$ satisfies:
\[
J^2 = \pm 1, \quad JD_F = D_F J, \quad J\gamma_F = \pm \gamma_F J.
\]

The dynamics of this noncommutative space are given by the spectral action principle, where the action $S$ is defined as:
\[
S = \operatorname{Tr} \, f\left(\frac{D}{\Lambda}\right),
\]
where $f$ is a cutoff function, with $f$ even, as in Section 16.5, and $\Lambda$ is a high-energy scale. The spectral action captures both the Einstein-Hilbert action for gravity and the Standard Model action for matter and gauge fields, the fermion terms coming from the fermionic action $\frac12\langle J\tilde\psi,D\tilde\psi\rangle$ added to the spectral action, where $\tilde\psi$ is the fermion field.
The finite spectral shape  $(\mathcal{A}_F, \mathcal{H}_F, D_F)$ provides a powerful framework in which the geometry of the Standard Model is encoded in algebraic terms, with the Higgs field arising naturally from the inner fluctuations of the Dirac operator. This construction achieves a synthesis of gravity and gauge interactions within a single geometric framework.

\section{Emerging geometry}

\label{emerging}

The most compelling argument presented in this section is that the intricate geometry of the Standard Model was not engineered by hand; rather, it emerged unbidden from a purely mathematical quest. It was a fundamental geometric problem, rooted in the algebraic formalism of noncommutative geometry, that led to this unexpected physical result. 

\medskip

The motivating question was this: \emph{What is the most economical manner to encode an arbitrary compact 4-dimensional spin manifold?} A.~Chamseddine, A.~Connes and V.~Mukhanov sought an algebraic relation,  akin to the Heisenberg commutation relation, that would leverage the power of noncommutativity to ``shrink'' or compress the algebraic encoding of the manifold's coordinate algebra. 

\medskip

To achieve this, they took inspiration from a historical masterstroke. Just as Hamilton, and later Dirac, successfully packaged the components of momentum into a single unified entity, which at the quantum level becomes the Dirac operator via the use of gamma matrices,   they sought to do the same for \emph{space}. They wanted to package the four commuting coordinates of the manifold into a single operator, effectively creating a ``Feynman slash'' of the coordinates.

\medskip

Guided solely by this geometric optimization problem, one discovers that the solution requires a specific, small amount of finite-dimensional noncommutativity. This internal structure is provided by Clifford algebras, supplemented by a ``punctuation symbol,''  an operator $Y$ whose fourth power is the identity ($Y^4 = 1$). Because of this relation, the spectrum of $Y$ is remarkably simple (consisting of fourth roots of unity), allowing it to act as a fundamental punctuation symbol in the algebra of coordinates.

\medskip

When one rigorously proves that this algebraic encoding works, two astonishing facts emerge, perfectly bridging deep topology and fundamental physics:

\begin{enumerate}
    \item \emph{The physical miracle (the Pati-Salam extension):} The specific finite-dimensional Clifford algebras demanded by this purely geometric encoding are exactly those required to reconstruct the particle physics of the Standard Model. More precisely, they naturally generate the Pati-Salam model. This is a highly desirable, unified extension of the Standard Model because it enhances the electroweak sector in such a way that the theory becomes asymptotically free when the additional Higgs fields are composite, curing a known defect of the standard $U(1)$ hypercharge sector.
    
    \item \emph{The mathematical miracle (ramified coverings of $S^4$):} To prove that this single algebraic mechanism can generate \emph{all} arbitrary 4-dimensional spin manifolds, one must invoke a highly non-trivial topological theorem concerning the ramified coverings of the 4-sphere ($S^4$). In a beautiful convergence of disciplines, the physical requirement that the spacetime manifold admits a spin structure is the hypothesis the proof uses to resolve these ramified coverings.
\end{enumerate}

Thus, by simply asking how to optimally compress the coordinate algebra of a 4-manifold using a Dirac-like operator for space, one inevitably uncovers both the deep topological structure of 4-manifolds and the precise gauge structure of unified particle physics.

\medskip 

Let us now start slowly with a 1-dimensional example first. The geometry of a circle can be defined by a simple equation which is
$$ U^{-1} [D, U] =1,$$
where $U$ is a unitary ($U^{-1} = U^*$) acting on some Hilbert space on which the operator $D$ also acts as a selfadjoint operator. We should think of this equation as a version of Heisenberg's  commutation relation, where now $D$ plays the role of the momentum operator and $U$ the role of the position operator. The irreducible representations of this equation are  parametrized by a single number. In fact if we write this equation as 
$U^{-1}D U -D =1$,  we see that the spectrum of $D$ is invariant under a shift by 1 and hence is of the form $\alpha + \mathbb{Z}$, where $\alpha$ is a number between $0$ and $1$. We can then compute the spectrum of $U$ and find that it is $S^1$, the circle.  Now if we compute the distance between two points $A$ and $B$ in  the spectrum, using our quantum line element 
\[
d(A, B) = \sup \left\{ |f(A) - f(B)| : \|[D, f]\| \leq 1, \, \, f \in \mathcal{A} \right\},
\]
where $\mathcal{A}$ is the algebra of functions on the circle, we obtain the distance  function  for  a circle of  length $2 \pi$. 

\medskip 
Can we do a similar thing for a 2-sphere? The first thing to notice is that it is actually easier to describe the algebra $C (S^2, M_2(\mathbb{C}))$ of $2 \times 2$ matrix-valued functions on $S^2$ than the algebra of scalar  functions.    In fact if we let $Y$ be the function $(x, y, z) \in S^2 \mapsto x \sigma_x +y\sigma_y +  z  \sigma_z,$ where $\sigma_x, $ etc. are  the Pauli spin matrices, then $Y^2 =I$ and any matrix  polynomial function 
on $S^2$ is just a polynomial function in $\sigma_x, \sigma_y, \sigma_z, Y,$ where $Y$   does not commute with the other variables. 
But how to cast the distance function on $S^2$?  Now the relevant equation in this case is 
\begin{equation}
\frac{1}{2}\left\langle Y\left[  D,Y\right]^2
\right\rangle =\,\gamma,  \label{yyytwo}%
\end{equation}
where $\gamma$ is the {\it chirality operator} which mathematically means a $\mathbb{Z}_2$-grading for the Hilbert space, and $\langle  \, \, \rangle$ is the conditional expectation, which is a normalized trace.

\medskip 

Now, is there a way to extend the above equation to any dimension?  The first thing that comes to  mind is the equation, which we call the \emph{higher Heisenberg relation}, 
\begin{equation}
\frac{1}{n!}\left\langle Y\left[  D,Y\right]^n
\right\rangle =\,\gamma,   \label{yyy}%
\end{equation}
where again the notation $\left\langle T\right\rangle $ means the \emph{normalized}
trace of $T=T_{ij}$ with respect to the  matrix algebra $M_{s}%
(\mathbb{C})$ ($1/s$ times the sum of the $s$ diagonal terms $T_{ii}$). 
Let $M$ be a spin Riemannian manifold of even dimension $n$ and
$(\mathcal{A},\mathcal{H},D)$ the associated spectral triple. It can be shown that for a smooth map $Y: M \to S^n$, if $Y$ satisfies equation \eqref{yyy}, then  the pullback of the volume form of $S^n$ is the volume form of $M$
\begin{equation}
 \gamma \left\langle Y\left[  D,Y\right]^n 
\right\rangle d\text{vol}_M  = n!\, Y^* d\text{vol}_{S^n},  \label{yyyvol}%
\end{equation}
and in particular $Y$ is locally invertible, that is, it must be a covering map. But $S^n$ is simply connected for $n \geq 2$. So $Y$ must be a diffeomorphism on each connected component of $M$.  Conversely it is not difficult to show that the round sphere satisfies equation \eqref{yyy}, and hence, by Moser's theorem on volume forms, so does every metric on the sphere with the same volume. So it follows that 
a solution
of the one-sided equation \eqref{yyy} exists if and only if $M$ decomposes as the disjoint union 
of spheres of unit volume, volumes being normalized so that the round sphere $S^n$ has total volume $1$. On each of these connected  components the unit
volume condition is the only constraint on the Riemannian metric which is
otherwise arbitrary for each component.	

\begin{figure}[H]
\begin{center}
\includegraphics[scale=0.6]{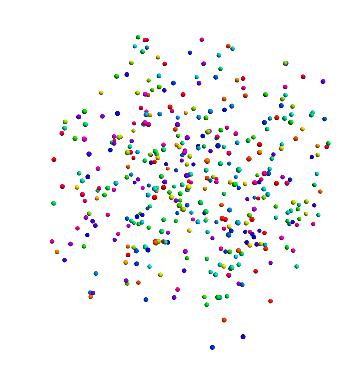}
\end{center}
\caption{Collection of tiny spheres \label{tiny} as solutions of the one-sided equation}
\end{figure}

It would seem at this point that only  a disjoint union of spheres  fits  in this
framework. And this would be disappointing of course. But there is a solution to this issue and to find it we have to look at a deep question in algebraic topology. Namely what is it that makes a topological space a smooth manifold?  The cohomology ring of a manifold  satisfies  Poincar\'e duality, but this is only a necessary condition and is not sufficient. It turns out that the Poincar\'e duality for $KO$-homology  goes a long way to abstractly characterize a manifold. But this structure already exists in the framework of spectral triples,   namely the real structure
$J$, an anti-linear isometry in the Hilbert space $\cH$ which is the algebraic
counterpart of charge conjugation in elementary particle physics. It is also related to Tomita's $J$ operator that sends an algebra into its commutant.  So let us see how this works.

\medskip 

We  take into account the real structure 
 $J$ and this gives the refinement  from  $K$ to $KO$. There are eight flavors of this  theory (corresponding to  the 8-fold periodicity of real Clifford algebras), and here we consider only one of these flavors.  Let now
 (with summation on indices $A$) 
 \begin{equation}\label{xxx}
 	Y=Y^{A} \Gamma_{A}, \ Y^4=1,\ Y^*Y=1, 
\end{equation}
where $Y \in C^{\infty}(M, C_{+}\oplus C_{-}) $   is a Clifford algebra valued  smooth function on $M$ and $C = C_{+}\oplus C_{-}. $ 
This leads us to refine the quantization
condition by taking $J$ into account as the two-sided equation
\begin{equation}
\frac{1}{n!}\left\langle Z\left[  D,Z\right]^n  \right\rangle
=\gamma, \label{jqq}
\end{equation}
where $Z=2EJEJ^{-1} -1$ and 
 $E$ is the spectral projection of the unitary 
$Y$    for the eigenvalues $1$ and $i$.
It turns out  that in dimension $n=4$,  the irreducible pieces  give the Clifford algebras
$$C_{+}=M_{2}(\mathbb{H}),\  \  \  C_{-}=M_{4}(\mathbb{C}),$$
 which give the algebraic constituents of the Standard Model. 
For more technical details the reader can consult the endnotes to this chapter.\endnote{%
The Hilbert space splits according to the spectrum of $Y^2$ as a direct sum $\cH=\cH(+)\oplus \cH(-)$, with 
$$
Y=Y_{+}\oplus Y_{-}, \ \ Y_{\pm}^2=\pm 1, \ \ Y_{\pm}^*=\pm Y_{\pm},
\ \
Y_{\pm}=Y^{A}_{\pm}\Gamma_{A,\pm}.
$$
For $\kappa\in \{\pm 1\}$ the $\Gamma_{A,\kappa}$ fulfill in $\cH(\kappa)$ the Clifford relations
$$
\left\{  \Gamma_{A,\kappa},\Gamma_{B,\kappa}\right\}
=2\kappa\,\delta_{AB},\ (\Gamma_{A,\kappa})^{\ast}=\kappa\Gamma_{A,\kappa}.
$$
The compatibility with  $J$ is given by the relations:
 $$
 JY^2=-Y^2J, \ [Y,JYJ^{-1}]=0.
 $$
Let $C_{\pm}=C(\Gamma_{A,\pm})$ be the algebra generated over $\R$ by the $\Gamma_{A,\pm}$. 
In $\cH(+)$, $C_+$ commutes with $C'_-=JC_-J^{-1}$ to take into account the relation $[Y,JYJ^{-1}]=0$. We thus view $Y$ as a smooth section:
 $$Y=Y_{+}\oplus Y_{-}\in C^{\infty}(M,C_{+}\oplus C_{-}).$$
Together with the two-sided equation \eqref{jqq} one requires
$[D,Y^2]=0$, and $E$ is the spectral projection $E_{+}\oplus E_{-}$ of the unitary 
$Y=Y_{+}\oplus Y_{-}$ for the eigenvalues $1$ and $i$:   $$E=E_{+}\oplus E_{-}=\frac{1}{2}(1+Y_{+})\oplus\frac{1}{2}(1-iY_{-}).$$

The irreducible pieces of $C_{\pm}$ in dimension $n=4$,
 which give the algebraic constituents of the Standard Model
exactly in the form of the previous work of A.~Chamseddine and A.~Connes, can be read from the following table:
\begin{center}
\begin{tabular}{|c|c||c|c|}
  \hline
  $p-q$  &  Cliff$_{p,q}(\R)$&$p-q$  &  Cliff$_{p,q}(\R)$\\
  mod $8$ & $n=p+q$& mod $8$& $n=p+q$\\
   \hline
    & &&\\
 0 &  $M(2^{n/2},\R)$& 1 &$M_u(\R)\oplus M_u(\R)$ \\
 &&& $u=2^{(n-1)/2}$\\
  \hline
  & &&\\
  2  &  $M(2^{n/2},\R)$& 3&$M(2^{(n-1)/2},\C)$ \\
  &&&\\
  \hline
  &&& \\
 4&     $M(2^{(n-2)/2},\H)$& 5& $M_v(\H)\oplus M_v(\H)$\\
    &&& $v=2^{(n-3)/2}$\\
  \hline
  & & &\\
  6 &   $M(2^{(n-2)/2},\H)$ & 7 & $M(2^{(n-1)/2},\C)$\\
  &&&\\
    \hline
    \end{tabular}
\bigskip
\end{center}}
Indeed in dimension $n=4$  one needs $n+1=5$ gamma matrices, and the irreducible pieces of the Clifford algebras Cliff$_{p,q}(\R)$ are $M_{2}(\mathbb{H})$ for $(p,q)=(5,0)$ and $M_{4}(\mathbb{C})$ for $(p,q)=(0,5)$. Moreover 
in the $4$-dimensional case one has 
\[
\left\langle Z\left[  D,Z\right]  ^{4} \right\rangle_{+} =\frac{1}{2}\left\langle
Y_{+}\left[  D,Y_{+}\right]  ^{4} \right\rangle +\frac{1}{2}\left\langle Y_{-}^{\prime
}\left[  D,Y_{-}^{\prime}\right]  ^{4} \right\rangle ,
\]
where $Y'_{-}=i J Y_{-}J^{-1}$ and $\langle  \, \, \rangle_{+}$ is the normalized trace restricted to $\cH(+)$. 
One
now gets two maps $Y_{\pm}:M\rightarrow S^{n}$ while  \eqref{jqq}
becomes, up to normalization,
\begin{equation}
\det\left(  e_{\mu}^{a}\right)  dx_{1}\wedge\cdots\wedge dx_{n}  =Y^{*}_{+}(\rho)+Y^{*}_{-}(\rho), \label{qqq}
\end{equation}
where $Y^{*}_{\pm}(\rho)$ is the pullback of the  volume   form $\rho$
of the sphere.

\medskip 
For an $n$-dimensional smooth compact connected oriented manifold $M$, we let 
$D(M)$ be the set of pairs of smooth maps
$\phi_{\pm}:M\rightarrow S^{n}$ such that the differential form
\[
\phi_{+}^{*}(\rho)+\phi_{-}^{*}(\rho)=\omega
\]
does not vanish anywhere on $M$ 
($\rho$ is the volume form on the round sphere $S^{n}$, normalized to total volume $1$).
Let us define
\[
q_M:=\{\mathrm{deg}(\phi_{+})+\mathrm{deg}(\phi_{-})\mid(\phi_{+}%
,\phi_{-})\in D(M)\}
\]
where $\mathrm{deg}(\phi)$ is the topological degree of 
$\phi$.	
The main result on the emergence of geometry is the following\endnote{A.~Chamseddine, A.~Connes and V.~Mukhanov,
\emph{Geometry and the Quantum: Basics}, JHEP 12 (2014) 098.\newline
A.~Chamseddine, A.~Connes and V.~Mukhanov,
\emph{Quanta of Geometry: Noncommutative Aspects}, Phys. Rev. Lett. 114 (2015) 091302.}:

\begin{enumerate}
\item Let $M$ be a compact connected oriented spin Riemannian manifold of dimension
$4$. Then a solution of \eqref{qqq} exists if and only if the volume of $M$ is
quantized to belong to the invariant $q_{M}\subset\mathbb{Z}$.
\item Let $M$ be a smooth connected oriented compact spin $4$-manifold.
Then  $q_M$ contains all integers $m\geq5$.
\end{enumerate}

\begin{figure}[H]
\begin{center}
\includegraphics[scale=0.5]{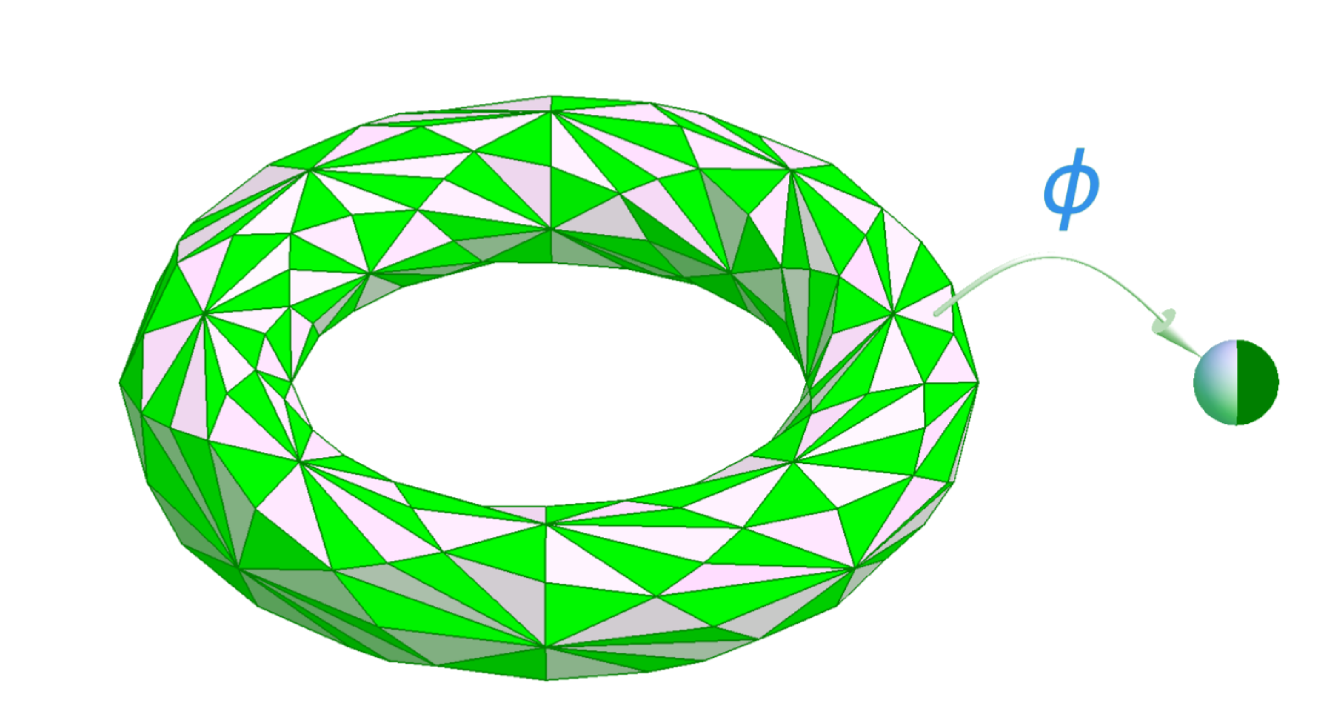}
\end{center}
\caption{A ramified cover of the sphere. }
\end{figure}

\section{Entropy and spectral action}

Now there is more to this story  because when we discussed the spectral action, 
\[
S[D] = \text{Tr}(f(D^2/\Lambda^2)),
\]
we had no particular way of choosing the test function $f$ that was put inside the trace in order to define the spectral action.
It turns  out that this issue has a possible solution, which of course needs to be tested and compared with experiments, and this would require a lot of time. 
The hint for a  solution comes from the following result.
The point is that, after all, this whole theory is based on the idea that the geometry of spacetime is in fact completely specified by fermions.
More precisely, this geometry is specified by the Dirac propagator, which is purely fermionic.
But one knows that in physics, the fermions are not conserved, and that it is not  possible to restrict to the one-particle space for fermions.
The great discovery of Dirac  was  that,  for instance, you don't just have electrons, but you also have positrons, and you have annihilation and creation of particles, and so on.
So  it is natural to try, and this was done,  to understand the spectral action, not in terms of the one-particle fermions, but in terms of what happens when you quantize, that is, when you second quantize the fermions.
And when you do that there is the amazing story of the Dirac sea that we have discussed already in  Section \ref{DiracElectron} on the Dirac equation. 
What one is dealing with, mathematically speaking, is an  infinite-dimensional Clifford algebra. 

\medskip 
This infinite-dimensional Clifford algebra inherits from the one-particle space a canonical time evolution, which is dictated by the Dirac operator (see below).
So what one has is what is called a $C^*$-dynamical  system.
And when one has a $C^*$-dynamical system, the natural thing to do is to look at the KMS equilibrium states and to analyze these states.
Now it turns out that when one does that, one falls back on the Dirac sea, and  one finds out that there is a way then to measure the entropy of equilibrium states.
The entropy in the sense of von Neumann.
Computing  this entropy, one obtains a very particular test function for the spectral action.

\medskip 

So first of all, one obtains a spectral action, which is an amazing fact.
Second of all, one obtains a very particular test function, which is dictated by the computation and which one has to input in order to get a specific form of the spectral action for this very particular test function.
Moreover, as it turns out, when you compute the asymptotic expansion associated to this test function, certain constants appear, and these constants are in fact related to the values of the Riemann zeta function at odd integers, which again is an absolutely amazing fact, and which shows  the mystery which is uncovered by   this calculation.

\medskip 
More precisely\endnote{The original fermionic case  is  in: A. H. Chamseddine, A. Connes, and W. D. van Suijlekom, Entropy and the spectral action.
Comm. Math. Phys. 373 (2020). The bosonic case is treated in:    R. Dong, M. Khalkhali, and W. D. van Suijlekom, Second quantization and the spectral action.
J. Geom. Phys. 167 (2021).},  we know that for  $x>0$, the entropy of the partition of the unit interval into two intervals with ratio of size $x$  is given by 
$$
\cE(x):=\log (x+1)-\frac{x \log (x)}{x+1}.
$$	
 Let $C:={\rm Cliff}_\C(\cH_\R)$	be the complexified Clifford algebra of the underlying real Hilbert space $\cH_\R$ and $\alpha_t\in \Aut(C)$  be the one-parameter group of automorphisms associated to $\exp(itD)\in \Aut(\cH_\R)$.
 Then,  for any $\beta>0,$ there exists a unique KMS$_\beta$ state $\psi_\beta$ on the $C^*$-dynamical system $(C,\alpha_t)$. 
 Now if the operator $\exp(-\beta\vert D\vert)$ is of trace class, the state $\psi_\beta$ is of type I and its von Neumann entropy can be shown to be 
equal to the spectral action $\Tr(h(\beta D))$ for the spectral function $h(x):=\cE(e^{-x})$.

\medskip

The function $h(x):=\cE(e^{-x})$ is an even positive function of the variable $x\in \R$. Its derivative is 
$$
h'(x)=- \frac{x}{4 \cosh ^2\left(\frac{x}{2}\right)}.
$$
The odd zeta values show up in the even-dimensional case for the coefficients of negative powers of $\beta$ in the asymptotic  expansion for $\beta\to 0$ and in the odd-dimensional case for the coefficients of positive powers of $\beta$. 
In $\Tr(h(\beta D))$, with $t=\beta^2$, the coefficient of $t^{a}$ in the heat expansion is multiplied by the universal factor
$$
\gamma(a)=\frac{1-2^{-2a}}{a}\pi^{-a}\xi(2a)
$$	
where $\xi(s):=\frac 12 s(s-1)\pi^{-\frac s2}\Gamma(\frac s2) \zeta(s)$ is the Riemann $\xi$ function introduced by Riemann in his  1859 paper on the distribution of primes. It is an entire function. 

\medskip 
The functional equation of zeta gives a duality between the coefficients of the high-energy expansion in even dimension and the coefficients of the low-energy expansion in the odd-dimensional case. We record the first few of  these values in the following table:

$$
\begin{array}{c}
 \gamma (-2)=\frac{225 \zeta (5)}{4} \\
 \gamma \left(-\frac{3}{2}\right)=\frac{14 \pi ^{7/2}}{45} \\
 \gamma (-1)=\frac{9 \zeta (3)}{2} \\
 \gamma \left(-\frac{1}{2}\right)=\frac{\pi ^{3/2}}{3} \\
 \gamma (0)=\log (2) \\
 \gamma \left(\frac{1}{2}\right)=\frac{1}{2 \sqrt{\pi }} \\
 \gamma (1)=\frac{1}{8} \\
 \gamma \left(\frac{3}{2}\right)=\frac{7 \zeta (3)}{8 \pi ^{5/2}} \\
 \gamma (2)=\frac{1}{32} \\
 \gamma \left(\frac{5}{2}\right)=\frac{93 \zeta (5)}{32 \pi ^{9/2}} \\
\end{array}
$$

Now all  this comes with  a dream!  The dream is  to stop saying, OK, you know that we want to understand somehow the laws of nature,
 but we still won't know,  even if we understand them,  why they are as they are!
So the idea now is the following.
The idea is that if we were able to   relate the spectral action to  entropy in a very convincing and testable  manner for {\it interacting} quantum fields, then it could be that we have found  the ultimate meaning of the action in physics as given by an entropy, the entropy of fermions,   which are  the ruling masters of the geometry.

\medskip 

\section{Truncated geometry}
 Finally, let us briefly discuss the idea of {\it truncated geometry}. By now, it should  be clear that the data of a spectral triple $(\mathcal{A}, \mathcal{H}, D)$ is all we need to probe a geometric space, at least as much as spectral information allows. We know that spectral information is all that we can rely on in reality when it comes to encoding information about a space, whether commutative or noncommutative. After all, points of a manifold are only idealizations or perhaps even illusions, and in reality, we can never see or test points of a manifold or a topological space. Yet, the information encoded in $D$, the Dirac operator, is, in a sense, also too much to be grasped by any single experiment. The spectrum of $D$ generally consists of an infinite set of real numbers, and realistically we can only hope to grasp the spectrum up to a certain cutoff energy limit $\Lambda$; this part of the spectrum would consist of a finite set of numbers. This is a kind of ultraviolet (UV) cutoff that is very common in quantum field theory and in the Wilsonian renormalization scheme. Spatially, we also cannot hope to probe a space at arbitrarily large distances and thus have to implement an infrared (IR) cutoff. All of this suggests that the data of the spectral shape of a classical space should be regarded as a first step towards a more realistic and experimentally friendly approach to space and geometry.

\medskip 

    When Grothendieck was going through the  small volume of Riemann's work,  as he recalled in his autobiographical memoir\footnote{See Section \ref{STandNCG}, where we quoted him.},  he noticed  that Riemann was aware of the possibility that working with a continuum was a simplification with respect to the reality, which instead could well be discrete, and, we would add, even finite. So,  as Grothendieck remarks, this is quite amazing since the normal attitude is to try to approximate the continuum by the discrete, for instance in physics as people do with lattice theories. Now there is quite a deep question which is hidden behind this and which motivates the development of these truncated geometries. The point is that it's very hard to believe that reality contains an infinite number of variables. Instead it is much more believable that somehow it's finite in an essential manner, but it looks  like  a continuum because of the incredibly small  distances involved when probing the fine structure.

\medskip 

First attempts to develop quantum gravity replacing space by a finite set of points are  in conflict with very elementary properties of quantum gravity. In fact, the first problem that comes to mind is  with respect to symmetries, because  finite sets don't have  continuous symmetries. The advantage of spectral shapes and their  {\it truncation},  to be introduced soon,  is that it can be done in a way which preserves the symmetries of the continuum limit. In a sense, the truncation performs the reduction to finiteness by purely spectral means. And when there are symmetries around, this spectral  truncation preserves them.

\medskip 

Let us explain how noncommutative geometry answers the ``finiteness quest" of quantum gravity by performing finite truncations of the geometric space,  restricting the continuum to a finite number of degrees of freedom. Early attempts to perform such truncations in the late 1990s sought to implement them within the strict framework of algebras in spectral triples. However, these efforts met with limited success. The underlying obstacle is that projecting a function space onto a finite band of frequencies (such as the lowest eigenspaces of the Dirac operator) inherently destroys the multiplicative structure; the product of two truncated functions generally exceeds the frequency cutoff and falls outside the truncated space.

\medskip

To resolve this, one must relinquish the requirement of an algebra and turn instead to the theory of \emph{operator systems}. An operator system is a complex subspace of a unital $C^*$-algebra that is closed under the involution and contains the identity, but is not necessarily closed under multiplication. At first glance, this framework appears too impoverished to support the rich geometric machinery of spectral triples. 

\medskip

Yet, this apparent lack of structure is profoundly deceptive. As revealed by the foundational theorems of Arveson, Choi, and Effros, operator systems possess a hidden rigidity. The missing internal multiplication is entirely compensated for by the hierarchical structure of matrix orderings,  specifically, the cones of positive elements in the matrix spaces $M_n(\mathcal{S})$ over the operator system $\mathcal{S}$. It turns out that this matrix structure is remarkably robust, promising to be sufficient to reconstruct the analytical and geometric tools that normally rely on the existence of an algebra, as it already does for the $C^*$-envelope and the propagation number.

\medskip

This realization opened a vast new landscape for noncommutative geometry. In joint work of Connes with Walter van Suijlekom,\endnote{Connes, A., and van Suijlekom, W. D. (2021). \textit{Spectral truncations in noncommutative geometry and operator systems.} Communications in Mathematical Physics, 383, 2021–2067.}  it was  demonstrated that operator systems provide the perfect mathematical vessel for spectral truncations.

\medskip

Furthermore, this framework connects deeply with joint work of Connes with Caterina Consani\endnote{Connes, A., and Consani, C. (2020). \textit{$\overline{\Spec\,\Z}$ and the Gromov norm.} Theory and Applications of Categories, 35, 155-178, arXiv:1905.03310.\newline Connes, A., and Consani, C. (2023). \textit{Riemann-Roch for $\overline{\Spec\,\Z}$.} Bulletin des Sciences Math\'ematiques, 187, 103293, arXiv:2205.01391.} concerning simplicial complexes that fail to be Kan complexes. The unifying conceptual theme in both the operator system truncations and the non-Kan simplicial structures is the emergence of relations that are reflexive and symmetric, but \emph{not transitive}. In a continuous space, equivalence relations (like exact position) are strictly transitive. However, in a truncated, finite-resolution geometry, the concept of ``proximity'' becomes a tolerance relation: a point $A$ may be indistinguishable from $B$, and $B$ indistinguishable from $C$, without $A$ being indistinguishable from $C$. Operator systems naturally encode this loss of transitivity, providing the precise mathematical language to describe the quantum blurring of spacetime at the Planck scale.

\medskip

The first explicit formulation of such a tolerance relation goes back to Henri Poincar\'e\endnote{Connes, A., and van Suijlekom, W. D. (2022). \textit{Tolerance relations and operator systems.} Acta Scientiarum Mathematicarum (Szeged), 88, 101-129, arXiv:2111.02903.}. In his philosophical reflections on the physical continuum, Poincar\'e considered the operational reality of probing a space only up to a finite resolution $\epsilon$. If one defines a relation where two points are deemed indistinguishable if their distance is strictly less than $\epsilon$, this relation is manifestly reflexive and symmetric, but it fundamentally fails to be transitive. If $A$ is indistinguishable from $B$, and $B$ from $C$, it does not follow that $A$ is indistinguishable from $C$.

\medskip

Poincar\'e had deeply pondered this discrepancy between the mathematical continuum and physical measurement. In our modern operator-algebraic context, such a non-transitive tolerance relation naturally generates an operator system. For instance, one can consider the space of matrices or continuous integral kernels whose support is strictly confined to the $\epsilon$-neighborhood of the diagonal. Because the relation is not transitive, the composition of two such operators will generally spread beyond the $\epsilon$-neighborhood. Consequently, this space of operators is not closed under multiplication and fails to be an algebra, yet it forms an operator system, a non-unital one in the case of continuous kernels.

\medskip

Thus, when one invokes the fundamental physical concept of coarse graining, analyzing a spacetime only up to a finite Planckian resolution $\epsilon$, it becomes evident that the appropriate mathematical framework to capture this viewpoint is precisely that of operator systems.

\medskip

This realization dictates an obvious and vast research program: to systematically take the rich conceptual apparatus that has been so fruitful in noncommutative geometry and extend it to the broader category of operator systems. One faces the formidable but fascinating challenge of defining generalized notions of $K$-theory, $K$-homology, cyclic cohomology, and the full machinery of spectral triples entirely within this non-multiplicative setting.

\medskip

This program is particularly promising and structurally rich because an operator system does not exist in a vacuum. By the foundational theorems of the subject, every operator system canonically generates an associated $C^*$-algebra (such as its $C^*$-envelope or universal $C^*$-algebra). This enveloping algebraic structure provides a vital bridge, suggesting that while the observable geometry at scale $\epsilon$ is merely an operator system, it is always intimately shadowed by a full noncommutative algebra, allowing one to recover algebraic tools globally while respecting the truncated, coarse-grained nature of the space locally.

\medskip

In this situation, in a sense,  you have more information, and this looks paradoxical.  You have more information than the star algebra because what you have is a star algebra which is associated to the operator system, but inside this star algebra you have the relevant part somehow which is the operator system. It takes good examples and time to get acquainted with that, but it's certainly a good development  which probably will have its bearing on the problem of really finding a good model for the universe.

\medskip 

So what should we do to incorporate these cutoffs? We shall now present a mathematical scheme, a generalization of spectral shapes, which we call a \textit{truncated spectral shape}, that captures this situation.

\medskip

Let $(\mathcal{A}, \mathcal{H}, D)$ be a spectral triple and let $P: \mathcal{H} \to \mathcal{H}$ be a projection. The triple $(P \mathcal{A} P, P \mathcal{H}, PDP)$ gives a first approximation of a truncated spectral triple. Usually, we take $P = P_{\Lambda}$ to be the projection onto the finite-dimensional subspace of $\mathcal{H}$ obtained by taking the direct sum of the eigenspaces with eigenvalues in the range $\left[-\frac{\Lambda}{2}, \frac{\Lambda}{2}\right]$. Now what happens is that while $P\mathcal{H}$ is still a Hilbert space and the truncated Dirac operator $PDP$ maps $P\mathcal{H}$ to itself, the set of operators $P \mathcal{A} P$ is not an algebra anymore. It is just a finite-dimensional $*$-closed subspace of $\mathcal{L}(\mathcal{H})$, the algebra of all bounded operators on $\mathcal{H}$. This is all fine, but what can we do with this data and in what sense is this a truncated (noncommutative) 
geometry?

\medskip 

The naive truncation described above does not in general encode the finite-dimensional analogue of the fundamental class in $K$-homology, and it is an open problem to develop this analogue in the setup of operator systems and obtain a general truncation preserving the fundamental role of the tensor product $\cA\otimes \cA^{\rm op}$. The extension of $K$-theory ideas to operator systems is actively developed by Walter van Suijlekom and his school.

\medskip

To summarize, truncated geometry provides a more realistic and experimentally viable approach to physical theories that incorporate energy cutoffs, such as quantum field theory and the Wilsonian renormalization scheme.
The concept of truncated geometry   extends the framework of spectral shapes  to account for physical  and experimental constraints. By incorporating cutoffs, truncated geometry offers a finite-dimensional approximation of geometric spaces, bridging the gap between abstract mathematical theory and physical reality\endnote{For more details we refer to  Connes, A., and  van Suijlekom, W. D. (2021). {\it Spectral truncations in noncommutative geometry and operator systems.} Communications in Mathematical Physics, 383, 2021–2067.}.

\section{Quantum gravity}
\begin{quote}
{\it ``Home is where one starts from. As we grow older\\
The world becomes stranger, the pattern more complicated\\
Of dead and living.''}\\
---T. S. Eliot,  East Coker (1940), Four Quartets

\end{quote}

The combination of Heisenberg's uncertainty principle and Einstein's general relativity  leads to profound implications for the nature of spacetime, particularly at  length scales smaller than the Planck length\footnote{ $\ell_P =  \sqrt{\frac{\hbar G}{c^3}} = 1.616255(18)\times 10^{-35}\,{\rm m} $} $\ell_P$ and in the vicinity of black holes. In fact, when the energy of a particle exceeds a certain threshold, it can cause the formation of a black hole. This threshold is related to the Schwarzschild radius of the black hole. In particular, if the energy of a particle is compressed within a region smaller than the corresponding Schwarzschild radius, gravitational collapse occurs, leading to the formation of a black hole.
 This statement is closely related to the concept of quantum gravity, which seeks to reconcile the principles of quantum mechanics and general relativity.
Thus, one possible consequence of combining quantum mechanics and general relativity is the idea that spacetime might not be smooth at very short distances, leading to a need to  abandon  the very idea of a classical spacetime.  We can  call this the demise of the classical spacetime paradigm. 

\medskip 

Various theories have been proposed as potential replacements for classical spacetime, which aim to incorporate both quantum mechanics and gravity. Examples include noncommutative geometry, string theory, loop quantum gravity,  causal sets, spin networks, random tensors, and  spin foams. Several of these theories postulate that spacetime is not continuous at small scales but rather has a discrete or granular, or even noncommutative,  structure. In these frameworks, the notion of smooth spacetime breaks down, and the traditional concept of a manifold is replaced by more intricate and complex structures.

\medskip 

While these proposed theories are still speculative and await experimental confirmation, they provide exciting avenues for exploring the fundamental nature of spacetime. They offer the potential to resolve the paradoxes and limitations that arise from trying to reconcile quantum mechanics and general relativity, providing a framework for understanding the behavior of matter and energy at the smallest scales.

\medskip

Now, let us examine the concept of {\it second quantization}  and its potential implications for quantum gravity. 
This is a fundamental question that still remains wide  open. The question at hand can be formulated as follows: what is the relationship between the many-particle formalism of quantum field theory and the underlying geometry of spacetime? 
We already  caught a  glimpse of a potential  answer when we observed that the Dirac propagator, which encodes the line element, undergoes a process of {\it dressing}  through quantum field corrections. This suggested that the geometry itself, represented by the Dirac propagator, undergoes a similar dressing phenomenon. However, the formalism we have discussed thus far only accounts for first quantization, and we cannot ignore the issue of second quantization. The quantum corrections to the line element  are merely the tip of the iceberg. The dressing effect occurs for all $n$-point functions involving fermions, extending beyond just the two-point function.

\medskip

Another crucial hint regarding the role of second quantization comes from the 
fact that the  second quantization of fermions can be invoked  to cast the spectral action as a measure of entropy. The key insight is that the action principle capable of describing the coupling between gravity and the Standard Model relies on the most general additive functional of spectral geometries. This functional depends on an arbitrary even function $f$ of a real variable, which defines the action as the trace of $f(D)$. As a preliminary step towards constructing a second-quantized version of spectral geometry from quantum field theory, the free functorial quantization of  fermions using Clifford algebras can be used. As we saw in the section on entropy and spectral action, by employing the Dirac operator to define a time evolution on this Clifford algebra, it can be shown  that the von Neumann entropy of the Boltzmann-Gibbs equilibrium states  corresponds to the spectral action associated with a function $f $ that bears deep connections to the Riemann zeta function. The situation in the bosonic case is a bit more complicated, but one can bring a chemical potential into the game and show that 
 the von Neumann  entropy and the average energy of the Gibbs state defined by the bosonic grand partition function are expressed as spectral actions.

\medskip 

\subsection{Waldhausen algebraic $K$-theory of spaces}

From a purely mathematical standpoint, the necessity to transition to a second-quantized higher level of geometry bears some resemblance to the evolution of $K$-theory. The development of topological $K$-theory by Atiyah and Hirzebruch, based on Bott periodicity, led to the fundamental  duality between $KO$-homology and $KO$-theory.   Now algebraic $K$-theory, a  refinement of topological $K$-theory, demands the establishment of a dual theory. Profound connections are expected to emerge between this dual theory and the theory of interacting quanta of geometry. It is worth noting that some of the most profound results concerning the topology of diffeomorphism groups of manifolds arise from the Waldhausen algebraic $K$-theory of spaces.

\medskip

Waldhausen's algebraic \( K \)-theory of spaces, often referred to as \( A \)-theory, is an extension of algebraic \( K \)-theory that incorporates homotopical methods to study spaces and their associated categories, particularly focusing on stable pseudo-isotopy spaces of manifolds. This theory provides crucial tools for understanding the topology of diffeomorphism groups of high-dimensional manifolds by connecting geometric and categorical data.
In topology, algebraic \( K \)-theory originally emerged to study projective modules over rings and vector bundles over spaces, with applications extending to spaces. When applied to the study of spaces, classical algebraic \( K \)-theory, as developed by Quillen, proved inadequate in capturing the higher homotopy-theoretic structure of manifolds. Waldhausen expanded on this by introducing a new kind of algebraic \( K \)-theory, which applies to categories with cofibrations and weak equivalences; its case for spaces, called \( A \)-theory, enables an in-depth study of diffeomorphism groups.
Waldhausen’s \( K \)-theory begins with a category \( \mathcal{C} \) that  possesses extra structure: a subcategory of cofibrations and a notion of weak equivalences, satisfying conditions similar to those in homotopy theory. This setup is called a \textit{Waldhausen category}. Key examples include:
\begin{itemize}
    \item The category of finite based CW complexes, with cellular inclusions as cofibrations and weak homotopy equivalences as weak equivalences.
    \item Categories of chain complexes over a ring, with quasi-isomorphisms as weak equivalences.
\end{itemize}

To define the \( K \)-theory of a Waldhausen category \( \mathcal{C} \), Waldhausen introduced the \textit{\( S \)-construction}, which builds a new category \( S_\bullet \mathcal{C} \), whose objects are filtrations by cofibrations in \( \mathcal{C} \), with chosen quotients.
The \textit{algebraic \( K \)-theory space} \( K(\mathcal{C}) \) is then defined by  taking  the loop space  of  the geometric realization of the subcategory \( wS_\bullet \mathcal{C} \) of weak equivalences in \( S_\bullet \mathcal{C} \):
\[
K(\mathcal{C}) = \Omega |wS_\bullet \mathcal{C}|.
\]
The \textit{algebraic \( K \)-theory spectrum} is constructed by iterating this process, providing a way to define higher \( K \)-groups:
\[
K_n(\mathcal{C}) = \pi_n(K(\mathcal{C})).
\]
For a topological space \( X \), \( A(X) \) denotes the \( K \)-theory space of the finite retractive CW complexes over \( X \), with cellular inclusions as cofibrations and homotopy equivalences as weak equivalences.
One of Waldhausen’s primary motivations was to understand the stable pseudo-isotopy spaces of manifolds. For a manifold \( M \), the space \( \text{Diff}(M) \) of diffeomorphisms can be examined through its relationship with the algebraic \( K \)-theory of the manifold. This connection comes from the fact that \( A(M) \) can detect isotopy classes and stable properties of diffeomorphisms on \( M \). Specifically:
\begin{itemize}
    \item {\it Pseudo-isotopy spaces}: The \textit{stable pseudo-isotopy space} \( P(M) \) of a manifold \( M \) is closely related to the algebraic \( K \)-theory space \( A(M) \), which captures stable topological data about the diffeomorphism group of \( M \).
    \item {\it Splitting}: Waldhausen showed that for a smooth manifold \( M \) there is a splitting
    \[
    A(M) \simeq Q(M_+) \times \text{Wh}^{\rm Diff}(M),
    \]
    where \( Q(M_+) \) is the stable homotopy of \( M \) and \( \text{Wh}^{\rm Diff}(M) \) is the smooth Whitehead space, whose loop space is the stable \( h \)-cobordism space of \( M \). This provides deep insight into the relationship between the homotopy type of \( A(M) \) and the space of diffeomorphisms.
    \item {\it Homotopy type of diffeomorphism groups:} By studying \( A \)-theory, one can investigate the homotopy type of diffeomorphism groups in terms of algebraic \( K \)-theory and thus gain information on the invariants that classify diffeomorphisms up to isotopy.
\end{itemize}

\begin{itemize}
\item Example 1: Point Space \( X = \ast \).
When \( X \) is a point, \( A(\ast) \) is the algebraic \( K \)-theory of the sphere spectrum. Its homotopy groups \( \pi_n A(\ast) \) contain the stable homotopy groups of spheres as a direct summand, by Waldhausen's splitting.

\item Example 2: Higher-Dimensional Manifolds.
For a high-dimensional manifold \( M \), \( A(M) \) reflects the stable characteristics of the space of diffeomorphisms \( \text{Diff}(M) \). By considering the map
\[
A(M) \to A(\ast)
\]
induced by collapsing \( M \) to a point, one can study the contribution of \( M \)’s topology to the global structure of its diffeomorphism group.
Through its Whitehead factor, \( A(M) \) describes the space of \( h \)-cobordisms and pseudo-isotopies of \( M \) in a stable range, which, together with surgery theory, governs the diffeomorphism group of \( M \) in that range, as shown by Weiss and Williams. This relationship has led to applications in the classification of high-dimensional manifolds.
\end{itemize}

Waldhausen’s algebraic \( K \)-theory has become a cornerstone in modern topology. Its role in understanding diffeomorphism groups of manifolds exemplifies its utility in bridging categorical and geometric information. The theory's applicability to high-dimensional manifold theory and pseudo-isotopy problems continues to drive research in both algebraic \( K \)-theory and geometric topology. By  using the machinery of homotopy theory, Waldhausen’s \( A \)-theory equips topologists  with powerful tools to examine the intricate relationships between manifolds and their diffeomorphism groups.

\subsection{Gravity as a spontaneous symmetry-breaking phenomenon}

When one views gravity through the lens of noncommutative geometry, a profound shift in perspective occurs. As we have seen, applying the purely geometric spectral action to a spacetime whose fine structure is given by the product of a continuous manifold with a finite noncommutative space does not merely recover gravity. It recovers gravity \emph{minimally coupled to the Standard Model}. The spectral action thus possesses the remarkable property of generating the entire phenomenological Lagrangian of nature from a single, unified geometric principle.

\medskip

However, the most striking feature of this formulation is the nature of its underlying symmetry. The invariance group of the spectral action is not the diffeomorphism group of a specific  finite-dimensional manifold, nor the local gauge group of a specific principal bundle. Instead, it is a universal, infinite-dimensional symmetry group,  specifically, the unitary group (or symplectic group, due to the real structure $J$) of the underlying Hilbert space. This universal group exists once and for all, acting democratically on all possible candidate geometries. It is the fundamental symmetry of the quantum geometric space before any specific classical metric is chosen.

\medskip

The realization that gravity should be understood as a \emph{symmetry-breaking theory} is already foreshadowed by the behavior of the Higgs field in the spectral shape approach. In this framework, the Higgs field is not an external scalar added to the theory; it is an intrinsic component of the noncommutative metric. The physical role of the Higgs field is famously that of spontaneous symmetry breaking. The spectral action yields a potential for the Higgs field whose minima are highly degenerate. The gauge group, the unitaries of the algebra, acts transitively on this vacuum manifold. By fixing a specific minimum (the vacuum expectation value), the system spontaneously breaks the symmetry, whose would-be Goldstone bosons become the longitudinal modes of the massive W and Z bosons.

\medskip

Crucially, this exact same mechanism applies to gravitation itself. The universal symmetry group of the Hilbert space is vast. However, as soon as a specific classical metric emerges as a solution to the field equations, this infinite-dimensional symmetry is violently broken down to the finite-dimensional stabilizer of the whole geometry, the unitaries preserving both the algebra and the Dirac operator $D$, which are the isometries of that specific metric, times constant phases. The emergence of a fixed spacetime geometry is, therefore, fundamentally a process of spontaneous symmetry breaking.

\medskip

This structural parallel naturally suggests a bold thermodynamic paradigm for quantum gravity, deeply analogous to the behavior of the Bost-Connes system in quantum statistical mechanics. 

\medskip

We conjecture the following physical scenario: At extremely high temperatures---corresponding to energies well above the Planck scale---the dynamical system comprising all possible geometries exists in a unique KMS equilibrium state. In this high-temperature regime, the universal symmetry is fully unbroken. The state is totally chaotic and purely quantum; there is no classical geometry, no metric, and nothing resembling the spacetime continuum we perceive in our universe. 

\medskip

However, as the universe cools and the temperature drops below a critical threshold (increasing the inverse temperature $\beta$), the system undergoes a profound thermodynamic phase transition. The unique equilibrium state becomes unstable, and the universal symmetry is spontaneously broken. The system settles into one of a multitude of degenerate low-temperature phases. In this picture, the specific classical geometries that we observe, namely the macroscopic spacetimes governed by general relativity, are precisely these frozen, low-temperature phases of the broken symmetry.

\medskip

While we possess rigorous mathematical toy models of this phenomenon,  most notably the Bost-Connes system, which exhibits exactly this pattern of a unique high-temperature KMS state breaking into a Galois orbit of low-temperature states,   the challenge remains to fully map this thermodynamic phase transition onto the physical universe. Nevertheless, this framework provides a compelling physical narrative: the unification energy, close to the Planck scale, is not merely a scale where gravity becomes strong, but rather the critical temperature of a phase transition where the very fabric of spacetime crystallizes from a chaotic, symmetric quantum state.

 \newpage
\theendnotes
\setcounter{endnote}{0}

\chapter{Epilogue}
\label{epilogue}

\begin{quote}
{\it ``There are more things in heaven and earth, Horatio,\\
Than are dreamt of in your philosophy."}\footnote{\textit{Hamlet}, Act  I, Scene V, by William Shakespeare. }

\end{quote}

As promised earlier, here is an overview of the \textit{noncommutative landscape}, showing numerous theories and how they branch out from the notion of noncommutative space. In the preceding chapters, we explored these theories in considerable depth.

\begin{figure}[H]
\begin{center}
\includegraphics[width=\textwidth]{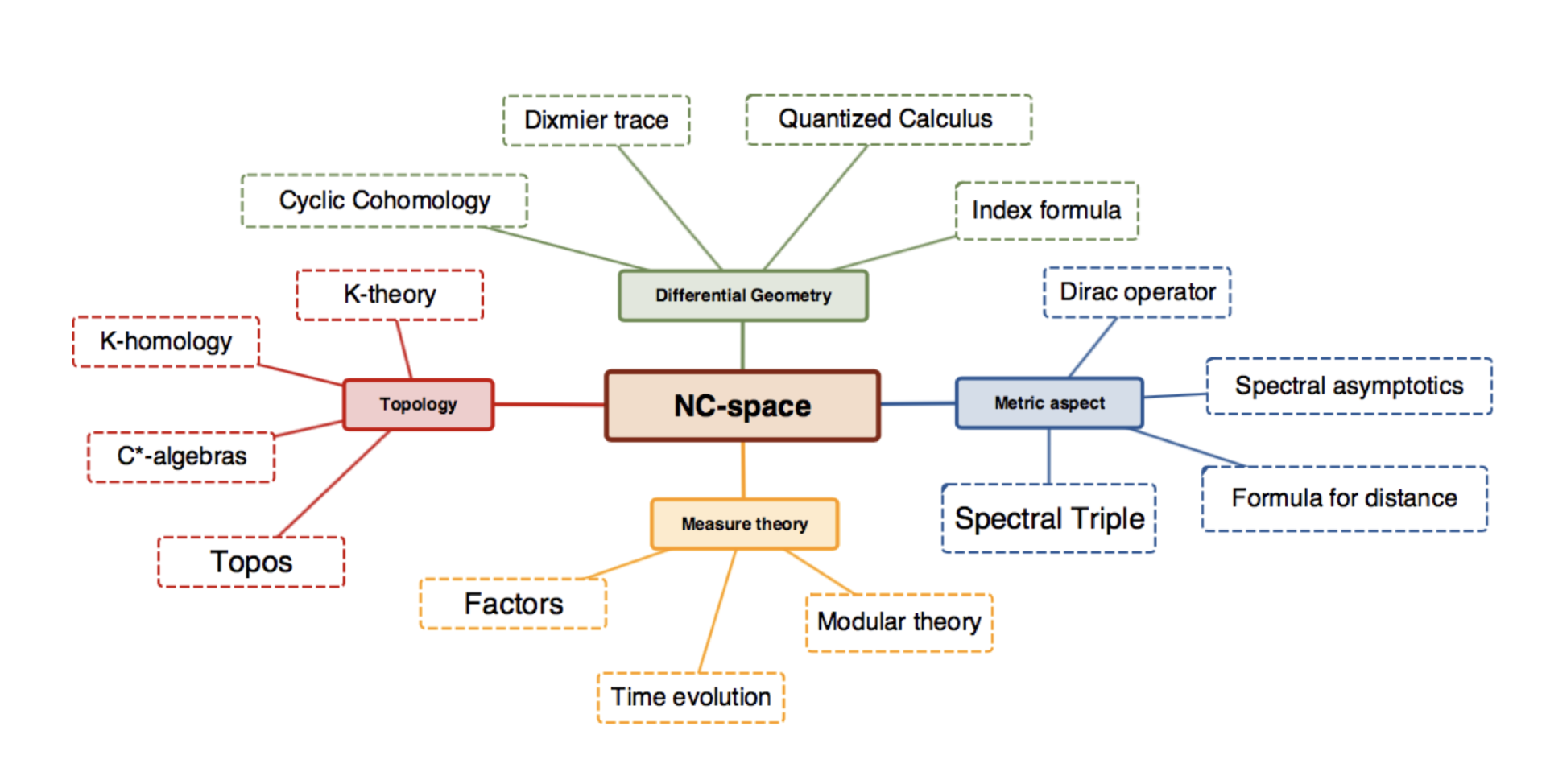}\\
\end{center}
\caption{The map of noncommutative geometry within mathematics.}
\end{figure}

\medskip

Note that this diagram does not capture the interactions between noncommutative geometry and physics. 
Let us therefore provide a brief list of developments in connection with physics that have emerged thus far. 
Some of these developments, mostly in item III below, we have already  discussed in the text. 
A very brief list of references  can be found in the endnotes to this chapter.\endnote{J. Bellissard,
{\it K-Theory of $C^*$-Algebras in Solid State Physics}, 
in Lecture Notes in Physics, Vol. 257, pp. 99–156, Springer, 1986.\\
J.  Bellissard, A. van Elst, H. Schulz-Baldes,
{\it The Noncommutative Geometry of the Quantum Hall Effect}, 
Journal of Mathematical Physics, 35 (1994), pp. 5373–5451.\\
J.~Bellissard,
\textit{Gap Labelling Theorems for Schrödinger Operators},
in \textit{From Number Theory to Physics}, Springer, 1992, pp.~538--630.\\
A.~Connes,
\textit{Noncommutative Geometry},
Academic Press, 1994.\\
A.~Connes and M.~Marcolli,
\textit{Noncommutative Geometry, Quantum Fields and Motives},
American Mathematical Society, 2008.\\
J. M. Gracia-Bondía, J. C. Várilly, H. Figueroa,
\textit{Elements of Noncommutative Geometry}, Birkhäuser, 2001.\\
H. Hessam, M.  Khalkhali, N. Pagliaroli, and L. S. Verhoeven, {\it From Noncommutative Geometry to Random Matrix Theory},   Journal of Physics A: Mathematical and Theoretical, Volume 55, Issue 41, 2022, article 413002, 38 pages. \\
E.~Prodan and H.~Schulz-Baldes,
\textit{Bulk and Boundary Invariants for Complex Topological Insulators: From K-Theory to Physics},
Springer, 2016.\\
W.~D.~van Suijlekom,
\textit{Noncommutative Geometry and Particle Physics},
Springer, 2015.}

\medskip 
I. Noncommutative Geometry in Solid-State Physics:
Solid-state physics  deals with the study of the behavior of solid materials. Noncommutative geometry has proven to be a powerful tool in understanding electronic properties of materials and topological phases of matter. By incorporating noncommutative algebraic structures, researchers have developed theoretical frameworks to describe the electronic structure of solids in terms of noncommuting  coordinates, providing a deeper understanding of phenomena such as the quantum Hall effect and topological insulators. Noncommutative geometry also offers a fresh perspective on the study of quasicrystals and disordered systems, where traditional geometric concepts may fail.
Topological phases of matter have attracted  significant attention in recent years due to their exotic properties and potential for robust information storage and manipulation. Noncommutative geometry plays a vital role in characterizing and classifying these phases. The application of noncommutative geometry  allows for the identification and classification of different topological invariants, such as Chern numbers and $K$-theory indices, which are crucial for understanding the robustness and stability of these phases. Noncommutative techniques also provide a natural framework to study anyons, which are particle-like excitations with fractional statistics that emerge in topologically ordered systems.

\medskip 

II. Noncommutative Geometry in Quantum Field Theory:
Quantum field theory (QFT) serves as the foundation for describing fundamental particles and their interactions. Incorporating noncommutative geometry into QFT provides a powerful framework to understand the geometry of spacetime at the smallest scales. By introducing noncommutative coordinates, researchers have developed noncommutative field theories, which exhibit new phenomena such as UV/IR mixing. Noncommutative field theories also offer a potential avenue for addressing the quantization of gravity and unifying quantum mechanics with general relativity.  

\medskip

Another potential use of the framework of noncommutative geometry is to give a solid base of geometric nature to  dimensional regularization,  as  used in renormalization. Indeed, 
the framework of noncommutative geometry gives room for spaces whose dimension spectrum is no longer formed of integers and which are not of fractal nature. However, one difficulty in this approach is to find a canonical model for such a space that would solve several problems  which occur with respect, for instance, to the use of the $\gamma_5$  matrix.  A long-term goal is to clarify the geometric meaning of renormalization
and to place dimensional regularization on a firm geometric foundation. 
 A second goal is to approach dimension 4 not by a straight line going from $4-\epsilon$  to 4 but by following a path: the singularity met in dimension 4 does not depend on the path chosen, all paths that agree there being made equivalent by the equisingular connections which rule the interpretation of renormalization through the Riemann-Hilbert correspondence. So far, the link with noncommutative geometry is less clear than the link with motivic Galois theory and with the cosmic Galois group. But at least noncommutative geometry gives a sufficiently flexible framework so that one can hope for a concrete geometric interpretation.

\medskip 

III. Noncommutative Geometry and the Standard Model of Elementary Particles:
The Standard Model of elementary particles describes the fundamental particles and the forces of nature other than gravity. Noncommutative geometry offers a new perspective on the geometric structure of the Standard Model and its extensions. Within this approach, the gauge theories describing electromagnetism
and the strong and weak nuclear forces, together with the
Brout-Englert-Higgs mechanism, are interpreted as manifestations
of the fine structure of spacetime.
This approach also provides a natural framework to address the hierarchy problem and offers potential avenues for unifying the interactions described by the Standard  Model.

 \newpage
\theendnotes
\setcounter{endnote}{0}

\end{document}